\documentclass[10pt,reqno]{amsart}
\ifdefined\pdfinfoomitdate
\fi
\ifdefined\pdftrailerid
\pdftrailerid{}
\fi
\ifdefined\pdfsuppressptexinfo
\fi
\usepackage[margin=1in]{geometry}
\usepackage{setspace}
\usepackage{tikz}
\usepackage[T1]{fontenc}
\usepackage{lmodern,amsmath,amssymb,amsthm,mathrsfs,mathtools,enumitem,booktabs,array,longtable,needspace,microtype,xcolor,hyperref,fancyhdr}
\hypersetup{hypertexnames=false,bookmarksdepth=3,colorlinks=true,linkcolor=blue!45!black,urlcolor=blue!45!black,citecolor=blue!45!black,pdftitle={Sharp Dirac thresholds for the generalized Oberwolfach problem},pdfauthor={Dong Yeap Kang, Abhishek Methuku, and Pablo Oviedo}}
\setlist{nosep,leftmargin=*}
\makeatletter

\renewcommand\part{\clearpage\thispagestyle{plain}%
  \@startsection{part}{0}{\z@}{-1.5\baselineskip}{1.2\baselineskip}%
  {\normalfont\Large\bfseries\centering\def\@secnumfont{\bfseries}}}
\newcommand\frontsubsection{\@startsection{subsection}{2}{\z@}%
  {1.0\baselineskip}{.4\baselineskip}{\normalfont\bfseries}}
\let\subsection\frontsubsection
\renewcommand\paragraph{\@startsection{paragraph}{4}{\z@}%
  {-.65\baselineskip}{.2\baselineskip}{\normalfont\itshape}}
\let\manuscript@tocwrite\@tocwrite
\def\manuscript@subsectiontype{subsection}
\def\@tocwrite#1#2{%
  \def\manuscript@headingtype{#1}%
  \ifx\manuscript@headingtype\manuscript@subsectiontype
    \ifx\@secnumber\@empty\else
      \manuscript@tocwrite{#1}{#2}%
    \fi
  \else
    \manuscript@tocwrite{#1}{#2}%
  \fi}
\makeatother
\newtheorem{theorem}{Theorem}[section]
\newtheorem*{problem}{Problem}
\newtheorem{conjecture}{Conjecture}
\newtheorem{question}{Question}
\newtheorem{lemma}[theorem]{Lemma}
\newtheorem{proposition}[theorem]{Proposition}
\newtheorem{corollary}[theorem]{Corollary}
\newcounter{localproof}
\newtheorem{localclaim}{Claim}
\newcommand{\startlocalclaims}{\stepcounter{localproof}\setcounter{localclaim}{0}}

\theoremstyle{definition}\newtheorem{definition}[theorem]{Definition}
\newtheorem{setting}[theorem]{Setting}
\newcommand{\ind}{\mathbf 1}
\title{Sharp Dirac thresholds for\\the generalized Oberwolfach problem}
\author{Dong Yeap Kang}
\author{Abhishek Methuku}
\author{Pablo Oviedo}
\date{December 2026}
\thanks{Dong Yeap Kang is supported by the National Research Foundation of Korea (NRF) grant funded by the Korea government (MSIT) No. RS-2023-00210430.}
\thanks{Abhishek Methuku is supported by a Simons award SFI-MPS-TSM-00025583 and the UIUC Campus Research Board Award RB25050.}

\begin{document}

\begin{abstract}
We prove an asymptotically sharp Dirac-type generalization of the
Oberwolfach problem, posed by Ringel in 1967, in which the decomposition may
use a prescribed list of possibly different spanning $2$-regular graphs.

For $r\ge3$, let $C_r$ denote the cycle of length $r$, and let $\delta_{C_r}$
denote the asymptotic Dirac threshold for $C_r$-decompositions, that
is, the infimum of $d\in[0,1]$ such that every sufficiently large
$C_r$-divisible $n$-vertex graph with minimum degree at least $dn$ has a
$C_r$-decomposition. For a nonempty set $\mathcal S\subseteq\{3,4,\ldots\}$,
let $\delta_{\mathcal S}:=\sup_{r\in\mathcal S}\delta_{C_r}$.

We show that, for every $\alpha>0$ and every nonempty
$\mathcal S\subseteq\{3,4,\ldots\}$, every sufficiently large $n$-vertex
$D$-regular graph with $D$ even and $D\ge(\delta_{\mathcal S}+\alpha)n$ has an
edge-decomposition into any prescribed list $F_1,\ldots,F_{D/2}$ of $n$-vertex
$2$-regular graphs whose cycle lengths lie in $\mathcal S$. The degree
condition is asymptotically best possible.

Together with known results on the values of $\delta_{C_r}$ for $r\ge3$, this
gives the
asymptotic Dirac threshold for the generalized Oberwolfach problem 
for every set $\mathcal S$ of cycle lengths. In particular, $D\ge(3/4+\alpha)n$
suffices for decompositions into any given collection of spanning $2$-regular
graphs, which is asymptotically best possible. Our theorem settles, in a stronger form,
conjectures of Glock--Joos--Kim--K\"uhn--Osthus (\emph{J. Eur. Math. Soc.},
2021) and Glock--K\"uhn--Osthus (\emph{Surveys in Combinatorics 2021}) on
sharp Dirac thresholds for the Oberwolfach problem. It also determines, for
every $r\ge3$, the asymptotic Dirac threshold for resolvable
$C_r$-decompositions of regular graphs.
\end{abstract}
\maketitle

\begingroup
\small
\setstretch{1.05}
\setlength{\parskip}{0pt}
\setcounter{tocdepth}{1}
\makeatletter
\renewcommand\@pnumwidth{3em}
\makeatother
\tableofcontents
\endgroup
\newpage
\section{Introduction}\label{sec:intro}

For\phantomsection\label{gls:cycle-decomposition-and-resolvability} graphs $F$ and $G$, an~\emph{$F$-decomposition} of $G$ is a
collection of edge-disjoint copies of $F$ whose edge sets partition
$E(G)$. It\phantomsection\label{gls:cycle-decomposition-and-resolvability:resolvable} is~\emph{resolvable} if these $F$-copies can be partitioned
into classes, each consisting of vertex-disjoint $F$-copies covering
all vertices of $G$. A \emph{$2$-factor} of $G$ is a spanning $2$-regular
subgraph, that is, a spanning collection of vertex-disjoint cycles.

The Oberwolfach problem, posed by Ringel in 1967 (see~\cite{guy1971}), is
one of the central problems on graph decompositions.

\begin{problem}[Ringel (1967)]
Let $n \geq 3$ be an odd integer, and let $F$ be any 2-regular graph on $n$ vertices. Does the complete graph $K_n$ have an $F$-decomposition?
\end{problem}

It generalizes two classical problems. If $F$ consists of $n/3$ disjoint
triangles, an $F$-decomposition of $K_n$ is a resolvable triangle
decomposition, as asked for $n=15$ in Kirkman's schoolgirl problem. If $F$ is a
Hamilton cycle, it is a Hamilton decomposition, which Walecki's classical
construction gives for every odd $n\ge3$.

Resolvable decompositions of complete graphs have a long history.
Ray-Chaudhuri and Wilson~\cite{ray1971solution} proved that $K_n$ has a
resolvable triangle decomposition if and only if $n\equiv3\pmod6$, and that,
for each fixed $k\ge2$, every sufficiently large $K_n$ with $k\mid n$ and
$k-1\mid n-1$ has a resolvable $K_k$-decomposition~\cite{RayChaudhuriWilson1973Resolvable}.
Lu~\cite{Lu1984} extended this to complete multigraphs, and Dukes and
Ling~\cite[Theorem~1.3]{DukesLing2007} to every fixed graph $F$ with at least
one edge, under the necessary divisibility conditions.\footnote{A gap in an
auxiliary existence argument in~\cite{DukesLing2007} was repaired by
Chan~\cite[Chapter~6]{Chan2010}.}
For Hamilton cycles, the Hamilton decomposition conjecture, posed by
Nash-Williams~\cite{NW1970,NW1971_2} and independently by
Jackson~\cite{J1979}, asserts in its sharp form that every $D$-regular graph on
$n$ vertices with $D\ge\lfloor n/2\rfloor$ contains $\lfloor D/2\rfloor$
pairwise edge-disjoint Hamilton cycles, which cover every edge when $D$ is even.
Csaba, K\"uhn, Lo, Osthus and Treglown~\cite[Theorem~1.1.3]{CsabaEtAl2016}
proved this conjecture for all sufficiently large $n$.

Approximate solutions of the Oberwolfach problem, in which edge-disjoint
copies of $F$ cover all but a small proportion of the edges of $K_n$, follow
from general packing results of Kim, K\"uhn, Osthus and
Tyomkyn~\cite{KKOT2019} and of Ferber, Lee and Mousset~\cite{FLM2017}.
Glock, Joos, Kim, K\"uhn and Osthus~\cite{GlockEtAl2021Oberwolfach} solved the
Oberwolfach problem for all sufficiently large $n$. In fact, they proved a more
general theorem that allows packing $\Omega(n)$ copies of one $2$-factor
together with spanning regular graphs of bounded degree that are
separable. Here, a graph is \emph{separable} if removing a small proportion of
its vertices leaves only components that are small relative to its order.
Since every $2$-regular graph is separable, their theorem also resolves the
Hamilton--Waterloo problem for large $n$, in which two different $2$-factors
may be prescribed.

In the \emph{generalized Oberwolfach problem}, the prescribed $2$-factors may
all be different. Following Keevash and Staden~\cite{KeevashStaden2022}, we
call an $n$-vertex graph $G$ \emph{$(\varepsilon,t)$-typical} if every set $S$
of at most $t$ vertices of $G$ has $((1\pm\varepsilon)p)^{|S|}n$ common
neighbors, where $p:=e(G)/\binom n2$ is the edge density of $G$. Informally,
$G$ is \emph{typical} if it is $(\varepsilon,t)$-typical with $\varepsilon$
small and $t$ large.
Keevash and Staden~\cite[Theorem~1.1]{KeevashStaden2022}
proved that, for every $\alpha>0$, there are $\varepsilon>0$ and
$t\in\mathbb{N}$ such that every sufficiently large $(\varepsilon,t)$-typical
$2q$-regular $n$-vertex graph with $q>\alpha n$ decomposes into any prescribed
list $F_1,\ldots,F_q$ of $2$-regular $n$-vertex graphs. Since $K_n$ is
typical, this settled the $2$-regular case of a conjecture of Glock, Joos,
Kim, K\"uhn and Osthus~\cite[Conjecture~1.4]{GlockEtAl2021Oberwolfach}, which
asserts that, for all sufficiently large $n$, $K_n$ decomposes into any
prescribed $n$-vertex regular graphs of bounded degree whose degrees sum to
$n-1$. For the history of the Oberwolfach problem and further variants,
see~\cite[Section~6]{GlockKuhnOsthus2021Survey}.

\subsection{Dirac thresholds}

A \emph{Dirac-type} theorem gives a degree condition that forces a graph or
hypergraph to contain a specified spanning or large subgraph. For a
decomposition problem, its \emph{Dirac threshold} is the infimum of
$d\in[0,1]$ such that every sufficiently large $n$-vertex graph that
satisfies the necessary divisibility conditions and has minimum degree at least
$dn$ has the required decomposition. For regular graphs, the minimum
degree is simply the degree. Apart from the theorem of Csaba, K\"uhn,
Lo, Osthus and Treglown on Hamilton decompositions, the exact results above
concern complete graphs, typical graphs, or regular graphs of degree very
close to their order: the results of Glock, Joos, Kim, K\"uhn and
Osthus~\cite[Theorem~5.1]{GlockEtAl2021Oberwolfach} and Keevash and
Staden~\cite{KeevashStaden2022} imply that there is $\varepsilon_0>0$ such that
every sufficiently large $D$-regular graph on $n$ vertices with even
$D\ge(1-\varepsilon_0)n$ has an $F$-decomposition for every $n$-vertex
$2$-regular graph $F$. It is natural to ask for the smallest degree that
ensures an $F$-decomposition. Glock, K\"uhn and
Osthus~\cite{GlockKuhnOsthus2021Survey} proposed the following conjecture.
Part~(i) was also proposed by Glock, Joos, Kim, K\"uhn and
Osthus~\cite[Conjecture~1.5]{GlockEtAl2021Oberwolfach}, and part~(ii) was
suggested in the discussion following their Conjecture~1.5.

\begin{conjecture}[Glock, K\"uhn and Osthus~\cite{GlockKuhnOsthus2021Survey}]\label{conj:gen_oberwolfach}
For any $\varepsilon > 0$, there exist integers $L$ and $n_0$ such that the following holds for all integers $n \geq n_0$.
Let $G$ be a $D$-regular graph on $n$ vertices for some even $D\in\mathbb{N}$, and let $F$ be a 2-regular graph on $n$ vertices.
\begin{enumerate}[label=\textup{(\roman*)}]
    \item If $D \geq (3/4 + \varepsilon)n$, then $G$ has an $F$-decomposition.

    \item If $D \geq (2/3 + \varepsilon)n$ and all cycles in $F$ have even length, then $G$ has an $F$-decomposition.

    \item If $D \geq (1/2 + \varepsilon)n$ and all cycles in $F$ have even length at least 6, then $G$ has an $F$-decomposition.

    \item If $D \geq (1/2 + \varepsilon)n$ and all cycles in $F$ have length at least $L$, then $G$ has an $F$-decomposition.
\end{enumerate}
\end{conjecture}

The coefficients $3/4$, $2/3$ and $1/2$ are best possible (see Proposition~\ref{prop:four:lower}, whose examples are based on the constructions in~\cite[Propositions~12.1 and~12.2]{BKLO2016}).
Exact bounds are known for two special cases.
When $F$ is a Hamilton cycle, the theorem of Csaba, K\"uhn, Lo, Osthus and
Treglown~\cite{CsabaEtAl2016} gives $D\ge\lfloor n/2\rfloor$, and when $F$
consists of $n/3$ disjoint triangles, Delcourt and
Postle~\cite{DelcourtPostle2026} recently announced $D\ge3n/4$ (see
Section~\ref{subsec:resolvable}).

Several approximate versions are known. Condon, Kim, K\"uhn and
Osthus~\cite{CKKO2019} proved a general packing theorem for bounded-degree
separable graphs, and Joos, K\"uhn and
Sch\"ulke~\cite{JKS2023} obtained approximate decompositions of uniform
hypergraphs into cycle factors with sufficiently long cycles. Delcourt and
Postle~\cite[Corollary~3.12]{DelcourtPostle2026} combined the fractional
triangle-decomposition theorem from their proof of the Nash-Williams conjecture
on triangle decompositions (see Section~\ref{subsec:cycle_decomp}) with the
result of Condon, Kim, K\"uhn and Osthus to show that, for every
$\varepsilon>0$ and all sufficiently large $n$, every $D$-regular graph on $n$
vertices with even $D\ge(3/4+\varepsilon)n$ contains at least
$(1-\varepsilon)D/2$ edge-disjoint copies of any given $2$-regular graph $F$
on $n$ vertices.

\paragraph{Our main result in brief.}
In this paper, we determine the Dirac threshold for the generalized Oberwolfach problem
asymptotically. In fact, we prove a more general statement: for every nonempty set
$\mathcal S$ of allowed cycle lengths, the Dirac threshold for decompositions
into prescribed $2$-factors whose cycle lengths lie in $\mathcal S$ equals the
largest of the Dirac thresholds for $C_r$-decompositions, over
$r\in\mathcal S$ (Theorem~\ref{thm:new:prescribed-factor}). In particular, we
prove Conjecture~\ref{conj:gen_oberwolfach} in full, in a stronger form: the
prescribed $2$-factors may all be different, and when all cycles have length at
least $L$, we determine the Dirac threshold asymptotically for every $L$
(Corollary~\ref{cor:new:factor-consequences}). We also show that, for every
$r\ge3$, the Dirac threshold for resolvable $C_r$-decompositions of regular graphs
equals the Dirac threshold for $C_r$-decompositions
(Corollary~\ref{cor:resolvable_threshold}).

\subsection{Dirac thresholds for cycle decompositions}\label{subsec:cycle_decomp}

Since the degree condition in our main theorem is expressed in terms of the
Dirac thresholds for decompositions into copies of a cycle of a fixed length, we
first recall the known results on these thresholds.

Let $C_r$ be a cycle of length $r\ge3$.
A\phantomsection\label{gls:cycle-divisibility} graph is~\emph{$C_r$-divisible} if and only if every vertex has even degree and its number of edges is divisible by $r$. If a graph has a $C_r$-decomposition, then it must be $C_r$-divisible.

\phantomsection\label{gls:cycle-decomposition-threshold}
The~\emph{Dirac threshold for $C_r$-decompositions} $\delta_{C_r}$ is the infimum of $d\in[0,1]$ for which every sufficiently large $C_r$-divisible graph on $n$ vertices with minimum degree at least $dn$ has a $C_r$-decomposition.
For\phantomsection\label{gls:explicit-cycle-threshold-constants} $r\ge3$, let
\begin{equation*}
 \tau_r:=\begin{cases}
 2/3,&r=4,\\
 1/2,&r\ge6\text{ even},\\
 1/2+1/(2r-2),&r\ge3\text{ odd}.
 \end{cases}
\end{equation*}

Barber, K\"uhn, Lo and Osthus~\cite[Propositions~12.1 and~12.2]{BKLO2016}
showed that $\delta_{C_r}\ge\tau_r$ for every $r\ge3$, and proved~\cite[Theorem 1.4]{BKLO2016} that
$\delta_{C_4}=2/3$ and $\delta_{C_r}=1/2$ for every even $r\ge6$. For odd
$r\ge3$, the equality $\delta_{C_r}=\tau_r$ had been conjectured (see, for
example,~\cite[Conjecture~1.3]{GranetHorsley2026}).
Joos and K\"uhn~\cite[Theorems~1.2 and~1.4]{JK2022} proved that $\delta_{C_r}\le1/2 + O(\log r/r)$.\footnote{In fact, they proved a more general result on a fractional $C_r^k$-decomposition of a dense $k$-uniform hypergraph. The graph case follows since every graph with minimum degree at least $(1/2 + \varepsilon)n$ is $(\varepsilon,4)$-connected in their sense.}
Bryant, Dukes, Horsley, Maenhaut and Montgomery~\cite{BryantEtAl2026} improved this to $\delta_{C_r} \leq 1/2 + 1/(2r-4)$ for every odd $r \geq 5$.
Delcourt and Postle~\cite[Theorem~1.8]{DelcourtPostle2026} proved the Nash-Williams
conjecture on triangle decompositions: every sufficiently large
$C_3$-divisible graph on $n$ vertices with minimum degree
at least $3n/4$ has a triangle decomposition. Together with the lower bound $\delta_{C_3}\ge\tau_3=3/4$ of Barber, K\"uhn,
Lo and Osthus~\cite[Proposition~12.1]{BKLO2016}, this gives
$\delta_{C_3}=3/4$.
Very recently, Granet and
Horsley~\cite[Theorem~1.4]{GranetHorsley2026} proved
$\delta_{C_r}=\tau_r$ for every odd $r\ge73$, and the remaining odd lengths
$5\le r\le71$ were settled by Hou, Hu and Wang~\cite[Theorem~1.2]{HHW2026}
and, independently, by Granet, Horsley and
Santrio~\cite[Theorem~1.1]{GranetHorsleySantrio2026}.
Consequently,
\begin{equation}\label{eq:intro:cycle-thresholds}
\delta_{C_r}=\tau_r\qquad\text{for every }r\ge3.
\end{equation}

\subsection{Our results}

For\phantomsection\label{gls:threshold-for-a-set-of-cycle-lengths} a nonempty set $\mathcal S\subseteq\{3,4,\ldots\}$ of cycle lengths, let
$\delta_{\mathcal S}:=\sup\{\delta_{C_r}:r\in\mathcal S\}$.
An \emph{edge-decomposition of $G$ into $F_1,\ldots,F_q$}
is a collection of edge-disjoint subgraphs $G_1,\ldots,G_q\subseteq G$ such
that $G_i\cong F_i$ for every $i\in[q]$ and
$E(G)=\bigcup_{i=1}^q E(G_i)$.

\Needspace{10\baselineskip}
\begin{theorem}\label{thm:new:prescribed-factor}
For every $\alpha>0$, there exists $n_0=n_0(\alpha)$ such
that the following holds for every nonempty $\mathcal S\subseteq\{3,4,\ldots\}$ and every $n\ge n_0$.
Let $D\in\mathbb{N}$ be even with $D\ge(\delta_{\mathcal S}+\alpha)n$.
Let $F_1,\ldots,F_{D/2}$ be $n$-vertex $2$-regular graphs
whose cycles have lengths in $\mathcal S$, and
let $G$ be an $n$-vertex $D$-regular graph.
Then $G$ has an edge-decomposition into $F_1,\ldots,F_{D/2}$.
\end{theorem}

The degree condition is asymptotically best possible for every $\mathcal S$.
Indeed, if $d<\delta_{\mathcal S}$, then $\tau_r=\delta_{C_r}>d$ for some
$r\in\mathcal S$, and the proof of Proposition~\ref{prop:four:lower} gives
arbitrarily large $n$-vertex $D$-regular graphs with $D$ even, $D\ge dn$ and
$r\mid n$ that have no $C_r$-decomposition. Such a graph has no
edge-decomposition into $F_1,\ldots,F_{D/2}$ when every $F_i$ consists of $n/r$
disjoint copies of $C_r$.

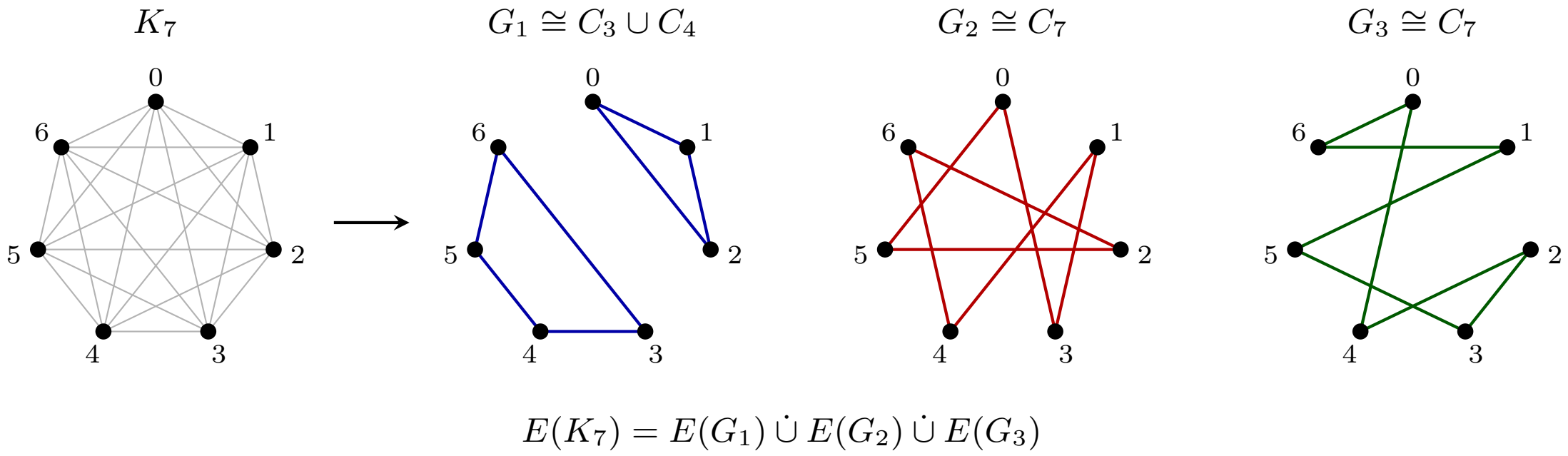
\begin{figure}[b]
\centering
\begin{tikzpicture}[x=1cm,y=1cm,font=\small,>=stealth,
 dot/.style={circle,fill=black,inner sep=1.5pt},
 first/.style={blue!65!black,thick},
 second/.style={red!70!black,thick,dashed},
 shared/.style={green!35!black,very thick},
 spoke/.style={black!45,thin},
 tag/.style={fill=white,inner sep=1pt,font=\scriptsize}]
\begin{scope}[shift={(0,0)}]
\coordinate (n0) at (0.0000,1.1200);
\coordinate (n1) at (0.8757,0.6983);
\coordinate (n2) at (1.0919,-0.2492);
\coordinate (n3) at (0.4859,-1.0091);
\coordinate (n4) at (-0.4859,-1.0091);
\coordinate (n5) at (-1.0919,-0.2492);
\coordinate (n6) at (-0.8757,0.6983);
\draw[black!30,thin] (n0)--(n1);
\draw[black!30,thin] (n0)--(n2);
\draw[black!30,thin] (n0)--(n3);
\draw[black!30,thin] (n0)--(n4);
\draw[black!30,thin] (n0)--(n5);
\draw[black!30,thin] (n0)--(n6);
\draw[black!30,thin] (n1)--(n2);
\draw[black!30,thin] (n1)--(n3);
\draw[black!30,thin] (n1)--(n4);
\draw[black!30,thin] (n1)--(n5);
\draw[black!30,thin] (n1)--(n6);
\draw[black!30,thin] (n2)--(n3);
\draw[black!30,thin] (n2)--(n4);
\draw[black!30,thin] (n2)--(n5);
\draw[black!30,thin] (n2)--(n6);
\draw[black!30,thin] (n3)--(n4);
\draw[black!30,thin] (n3)--(n5);
\draw[black!30,thin] (n3)--(n6);
\draw[black!30,thin] (n4)--(n5);
\draw[black!30,thin] (n4)--(n6);
\draw[black!30,thin] (n5)--(n6);
\node[dot] at (n0) {};
\node[font=\scriptsize] at (0.0000,1.3500) {$ 0 $};
\node[dot] at (n1) {};
\node[font=\scriptsize] at (1.0555,0.8417) {$ 1 $};
\node[dot] at (n2) {};
\node[font=\scriptsize] at (1.3162,-0.3004) {$ 2 $};
\node[dot] at (n3) {};
\node[font=\scriptsize] at (0.5857,-1.2163) {$ 3 $};
\node[dot] at (n4) {};
\node[font=\scriptsize] at (-0.5857,-1.2163) {$ 4 $};
\node[dot] at (n5) {};
\node[font=\scriptsize] at (-1.3162,-0.3004) {$ 5 $};
\node[dot] at (n6) {};
\node[font=\scriptsize] at (-1.0555,0.8417) {$ 6 $};
\node at (0,1.85) {$K_7$};
\end{scope}
\begin{scope}[shift={(4.05,0)}]
\coordinate (n0) at (0.0000,1.1200);
\coordinate (n1) at (0.8757,0.6983);
\coordinate (n2) at (1.0919,-0.2492);
\coordinate (n3) at (0.4859,-1.0091);
\coordinate (n4) at (-0.4859,-1.0091);
\coordinate (n5) at (-1.0919,-0.2492);
\coordinate (n6) at (-0.8757,0.6983);
\draw[blue!65!black,thick] (n0)--(n1);
\draw[blue!65!black,thick] (n0)--(n2);
\draw[blue!65!black,thick] (n1)--(n2);
\draw[blue!65!black,thick] (n3)--(n4);
\draw[blue!65!black,thick] (n3)--(n6);
\draw[blue!65!black,thick] (n4)--(n5);
\draw[blue!65!black,thick] (n5)--(n6);
\node[dot] at (n0) {};
\node[font=\scriptsize] at (0.0000,1.3500) {$ 0 $};
\node[dot] at (n1) {};
\node[font=\scriptsize] at (1.0555,0.8417) {$ 1 $};
\node[dot] at (n2) {};
\node[font=\scriptsize] at (1.3162,-0.3004) {$ 2 $};
\node[dot] at (n3) {};
\node[font=\scriptsize] at (0.5857,-1.2163) {$ 3 $};
\node[dot] at (n4) {};
\node[font=\scriptsize] at (-0.5857,-1.2163) {$ 4 $};
\node[dot] at (n5) {};
\node[font=\scriptsize] at (-1.3162,-0.3004) {$ 5 $};
\node[dot] at (n6) {};
\node[font=\scriptsize] at (-1.0555,0.8417) {$ 6 $};
\node at (0,1.85) {$G_1\cong C_3\cup C_4$};
\end{scope}
\begin{scope}[shift={(7.85,0)}]
\coordinate (n0) at (0.0000,1.1200);
\coordinate (n1) at (0.8757,0.6983);
\coordinate (n2) at (1.0919,-0.2492);
\coordinate (n3) at (0.4859,-1.0091);
\coordinate (n4) at (-0.4859,-1.0091);
\coordinate (n5) at (-1.0919,-0.2492);
\coordinate (n6) at (-0.8757,0.6983);
\draw[red!70!black,thick] (n0)--(n3);
\draw[red!70!black,thick] (n0)--(n5);
\draw[red!70!black,thick] (n1)--(n3);
\draw[red!70!black,thick] (n1)--(n4);
\draw[red!70!black,thick] (n2)--(n5);
\draw[red!70!black,thick] (n2)--(n6);
\draw[red!70!black,thick] (n4)--(n6);
\node[dot] at (n0) {};
\node[font=\scriptsize] at (0.0000,1.3500) {$ 0 $};
\node[dot] at (n1) {};
\node[font=\scriptsize] at (1.0555,0.8417) {$ 1 $};
\node[dot] at (n2) {};
\node[font=\scriptsize] at (1.3162,-0.3004) {$ 2 $};
\node[dot] at (n3) {};
\node[font=\scriptsize] at (0.5857,-1.2163) {$ 3 $};
\node[dot] at (n4) {};
\node[font=\scriptsize] at (-0.5857,-1.2163) {$ 4 $};
\node[dot] at (n5) {};
\node[font=\scriptsize] at (-1.3162,-0.3004) {$ 5 $};
\node[dot] at (n6) {};
\node[font=\scriptsize] at (-1.0555,0.8417) {$ 6 $};
\node at (0,1.85) {$G_2\cong C_7$};
\end{scope}
\begin{scope}[shift={(11.65,0)}]
\coordinate (n0) at (0.0000,1.1200);
\coordinate (n1) at (0.8757,0.6983);
\coordinate (n2) at (1.0919,-0.2492);
\coordinate (n3) at (0.4859,-1.0091);
\coordinate (n4) at (-0.4859,-1.0091);
\coordinate (n5) at (-1.0919,-0.2492);
\coordinate (n6) at (-0.8757,0.6983);
\draw[green!35!black,thick] (n0)--(n4);
\draw[green!35!black,thick] (n0)--(n6);
\draw[green!35!black,thick] (n1)--(n5);
\draw[green!35!black,thick] (n1)--(n6);
\draw[green!35!black,thick] (n2)--(n3);
\draw[green!35!black,thick] (n2)--(n4);
\draw[green!35!black,thick] (n3)--(n5);
\node[dot] at (n0) {};
\node[font=\scriptsize] at (0.0000,1.3500) {$ 0 $};
\node[dot] at (n1) {};
\node[font=\scriptsize] at (1.0555,0.8417) {$ 1 $};
\node[dot] at (n2) {};
\node[font=\scriptsize] at (1.3162,-0.3004) {$ 2 $};
\node[dot] at (n3) {};
\node[font=\scriptsize] at (0.5857,-1.2163) {$ 3 $};
\node[dot] at (n4) {};
\node[font=\scriptsize] at (-0.5857,-1.2163) {$ 4 $};
\node[dot] at (n5) {};
\node[font=\scriptsize] at (-1.3162,-0.3004) {$ 5 $};
\node[dot] at (n6) {};
\node[font=\scriptsize] at (-1.0555,0.8417) {$ 6 $};
\node at (0,1.85) {$G_3\cong C_7$};
\end{scope}
\draw[->,thick] (1.65,0)--(2.35,0);
\node at (5.8,-1.95) {$E(K_7)=E(G_1)\mathbin{\dot\cup} E(G_2)\mathbin{\dot\cup} E(G_3)$};
\end{tikzpicture}
\caption{A decomposition into spanning factors with different cycle structures.
The same seven labeled vertices appear in every panel, and each edge of
$K_7$ occurs in exactly one of $G_1,G_2,G_3$.}
\label{fig:intro:prescribed-factors}
\end{figure}

Theorem~\ref{thm:new:prescribed-factor} has several notable features.
\begin{itemize}
\item Previous exact results for arbitrary
prescribed $2$-factors concern $K_n$, typical graphs, or regular graphs of
degree at least $(1-\varepsilon_0)n$ for a small constant $\varepsilon_0>0$
(see the paragraph before Conjecture~\ref{conj:gen_oberwolfach}).
Theorem~\ref{thm:new:prescribed-factor} needs only a degree condition, and this condition is asymptotically best possible.
\item With $\mathcal S=\{3,4,\ldots\}$, so
that $\delta_{\mathcal S}=3/4$, it turns the approximate packing of Delcourt and
Postle~\cite[Corollary~3.12]{DelcourtPostle2026}, which covers all but a small
proportion of the edges, into a full decomposition into any prescribed list of
spanning $2$-regular graphs whenever $D\ge(3/4+\alpha)n$.
\item The threshold depends only on
the set of cycle lengths: decomposing into an arbitrary list of $2$-factors
whose cycle lengths lie in $\mathcal S$ requires asymptotically no larger
degree than is needed to guarantee a $C_r$-decomposition for every
$r\in\mathcal S$.
\item The prescribed factors may all have different
cycle structures (see Figure~\ref{fig:intro:prescribed-factors}), and $n_0$
depends only on $\alpha$, not on $\mathcal S$ or on the list.
\item With $\mathcal S=\{3\}$, it gives resolvable
triangle decompositions of $n$-vertex regular graphs with $3\mid n$ and even
degree at least $(3/4+\alpha)n$. With $\mathcal S=\{n\}$, it gives Hamilton decompositions of $n$-vertex
regular graphs of even degree at least $(1/2+\alpha)n$, since
$\delta_{C_n}=\tau_n\le1/2+1/(2n-2)$. These are asymptotic versions of the result on resolvable triangle
decompositions announced by Delcourt and Postle and of the theorem of Csaba,
K\"uhn, Lo, Osthus and Treglown on Hamilton decompositions.
\end{itemize}

Since $\delta_{C_r}=\tau_r$ for every $r\ge3$ by~\eqref{eq:intro:cycle-thresholds},
we have $\delta_{\mathcal S}=\sup\{\tau_r:r\in\mathcal S\}$, and hence
\begin{equation*}
 \delta_{\mathcal S}=
 \begin{cases}
 3/4,&3\in\mathcal S,\\
 2/3,&3\notin\mathcal S\text{ and }4\in\mathcal S,\\
 1/2+1/(2r_0-2),&3,4\notin\mathcal S\text{ and }r_0\text{ is the least odd element of }\mathcal S,\\
 1/2,&\mathcal S\subseteq\{6,8,10,\ldots\}.
 \end{cases}
\end{equation*}
Indeed,
$\tau_3=3/4>\tau_4=2/3>\tau_5=5/8$, the values $\tau_r$ for odd $r\ge5$
decrease in $r$, and $\tau_r=1/2$ for every even $r\ge6$.
In particular, we obtain the following corollary.

\begin{corollary}\label{cor:new:factor-consequences}
For every $\alpha>0$, there exists $n_0=n_0(\alpha)$ such
that the following holds for every odd integer $L\ge3$ and
every $n\ge n_0$.
Let $F$ be an $n$-vertex $2$-regular graph, and let $G$
be a $D$-regular graph on $n$ vertices, where $D$ is even.
Then $G$ has an $F$-decomposition in each of the following cases.
\begin{enumerate}[label=\textup{(\roman*)}]
\item Every cycle of $F$ has length at least $L$, and
$D\ge(1/2 + 1/(2L-2)+\alpha)n$.
\item Every cycle of $F$ has length at least four, and
$D\ge(2/3+\alpha)n$.
\item Every cycle of $F$ has even length at least six, and
$D\ge(1/2+\alpha)n$.
\end{enumerate}
\end{corollary}

Note that for even $L\ge6$, we have
$\delta_{\{L,L+1,\ldots\}}=\delta_{\{L+1,L+2,\ldots\}}$, so it suffices to consider
odd $L$ in Corollary~\ref{cor:new:factor-consequences}(i). The case $L=4$ is
covered by Corollary~\ref{cor:new:factor-consequences}(ii).

Corollary~\ref{cor:new:factor-consequences} implies
Conjecture~\ref{conj:gen_oberwolfach} as follows.
Corollary~\ref{cor:new:factor-consequences}(i) with $L=3$ gives
Conjecture~\ref{conj:gen_oberwolfach}(i), and
Corollary~\ref{cor:new:factor-consequences}(ii) and~(iii) give
Conjecture~\ref{conj:gen_oberwolfach}(ii) and~(iii), respectively.
Moreover, Corollary~\ref{cor:new:factor-consequences}(i) proves
Conjecture~\ref{conj:gen_oberwolfach}(iv) in a sharp quantitative form: for
every odd $L\ge3$, the degree bound $(1/2+1/(2L-2)+\alpha)n$ is asymptotically
best possible, as shown by $2$-regular graphs consisting of $L$-cycles, since
$\delta_{C_L}=1/2+1/(2L-2)$. In particular, in
Conjecture~\ref{conj:gen_oberwolfach}(iv) we may take $L$ to be any odd
integer with $L>1+1/\varepsilon$. Hence, Corollary~\ref{cor:new:factor-consequences}
proves Conjecture~\ref{conj:gen_oberwolfach} in full.

\subsection{Resolvable cycle decompositions}\label{subsec:resolvable}

Sharp Dirac-type results for resolvable decompositions have been much more
limited. Exact resolvable decompositions are known for regular graphs of degree
sufficiently close to their order~\cite{GlockEtAl2021Oberwolfach,KeevashStaden2022},
but these results do not attain the sharp Dirac threshold in general.
Let\phantomsection\label{gls:resolvable-cycle-decomposition-threshold} the \emph{Dirac threshold for resolvable $C_r$-decompositions of regular graphs}, $\delta^{\rm res}_{C_r}$, be the infimum of $d \in [0,1]$ for which there exists $n_0 \in \mathbb{N}$ such that for all integers $n \geq n_0$ divisible by $r$, every $D$-regular graph on $n$ vertices with even $D \geq dn$ has a resolvable $C_r$-decomposition.
Proposition~\ref{prop:four:lower} gives $\delta^{\rm res}_{C_r}\ge\tau_r=\delta_{C_r}$.
Its proof provides examples that are regular graphs of even degree just below
$\tau_r n$, with $n$ arbitrarily large and divisible by $r$, that have no
$C_r$-decomposition, and hence no resolvable $C_r$-decomposition. These are
obtained from the constructions of Barber, K\"uhn, Lo and
Osthus~\cite[Propositions~12.1 and~12.2]{BKLO2016}, modified for even $r$.
This raises the following question.

\begin{question}\label{qu:resolvable_threshold}
Is $\delta^{\rm res}_{C_r}=\delta_{C_r}$ for every integer $r\ge3$?
\end{question}

Delcourt and Postle~\cite{DelcourtPostle2026} recently announced
an affirmative answer to Question~\ref{qu:resolvable_threshold} for $r=3$, in the
stronger form that every sufficiently large $D$-regular graph on $n$ vertices
with $3\mid n$ and even $D\ge3n/4$ has a resolvable triangle decomposition (see
the paragraph following their Conjecture~3.11).
To the best of our knowledge, the sharp Dirac threshold for resolvable
$C_r$-decompositions was previously unknown for every fixed $r\ge4$.
Theorem~\ref{thm:new:prescribed-factor} with $\{r\}$ playing the role of
$\mathcal S$, applied with every prescribed factor consisting of $n/r$ disjoint
copies of $C_r$, gives $\delta^{\rm res}_{C_r}\le\delta_{C_r}$. Together with
the lower bound $\delta^{\rm res}_{C_r}\ge\delta_{C_r}$ given by
Proposition~\ref{prop:four:lower}, this answers Question~\ref{qu:resolvable_threshold}
affirmatively.

\begin{corollary}\label{cor:resolvable_threshold}
For every integer $r\ge3$,
$\delta^{\rm res}_{C_r}=\delta_{C_r}=\tau_r$.
\end{corollary}

In other words, resolvability comes for free: asymptotically, every regular
graph whose order is divisible by $r$ and whose even degree is large enough to
guarantee a $C_r$-decomposition has a resolvable $C_r$-decomposition.

The proofs of Theorem~\ref{thm:new:prescribed-factor} and
Corollaries~\ref{cor:new:factor-consequences} and~\ref{cor:resolvable_threshold}
are given in Section~\ref{sec:family:conclusion}.

\subsection{Proof ideas}\label{sec:intro:proof-ideas}

\begin{figure}[htbp]
\centering
\begin{tikzpicture}[x=1cm,y=.8cm,font=\small,
 v/.style={circle,fill=black,inner sep=2pt},
 spoke/.style={blue!65!black,semithick},
 rim/.style={black,line width=1.3pt}]
\draw[rounded corners=8pt,gray] (-6,-1.9) rectangle (-.4,1.9);
\draw[rounded corners=8pt,gray] (2.5,-1.9) rectangle (4.7,1.9);
\node at (-3.2,2.2) {$V(G)$};
\node at (3.6,2.2) {hubs};
\coordinate (o1) at (-4.8,1.05);
\coordinate (o2) at (-1.6,1.05);
\coordinate (o3) at (-1.6,-1.05);
\coordinate (o4) at (-4.8,-1.05);
\coordinate (hub) at (3.6,0);
\draw[spoke] (o1)--(hub) (o2)--(hub) (o3)--(hub) (o4)--(hub);
\draw[rim] (o1)--(o2)--(o3)--(o4)--cycle;
\node[v,label=above:$v_1$] at (o1) {};
\node[v,label=above:$v_2$] at (o2) {};
\node[v,label=below:$v_3$] at (o3) {};
\node[v,label=below:$v_4$] at (o4) {};
\node[v,label=right:$u_i$] at (hub) {};
\draw[rim] (-5.2,-2.4)--(-4.4,-2.4);
\node[anchor=west] at (-4.2,-2.4) {rim, a cycle of $G$};
\draw[spoke] (.1,-2.4)--(.9,-2.4);
\node[anchor=west] at (1.1,-2.4) {spokes};
\end{tikzpicture}
\caption{A wheel with hub $u_i$ whose rim is a $4$-cycle of $G$.}
\label{fig:overview:ordinary}
\end{figure}
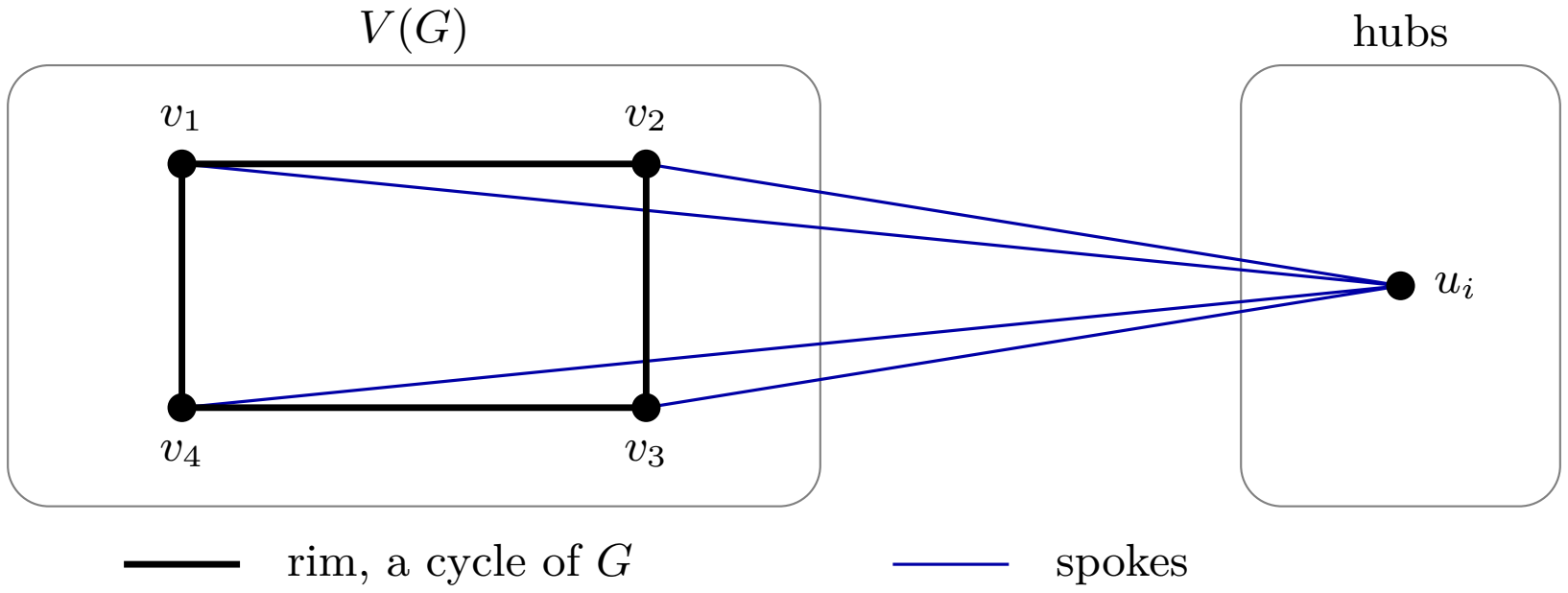

\paragraph{The wheel encoding.}
Let $G$ be an $n$-vertex $D$-regular graph with $D$ even, and let
$F_1,\ldots,F_{D/2}$ be the prescribed $n$-vertex $2$-regular graphs, as in
Theorem~\ref{thm:new:prescribed-factor}. Our proof of
Theorem~\ref{thm:new:prescribed-factor} builds on the wheel encoding of Keevash
and Staden~\cite{KeevashStaden2022}. For each $i\in[D/2]$, we add to $G$ a new
vertex $u_i$, called a~\emph{hub}, and join it to every vertex of $G$ by an
edge, called a~\emph{spoke}. We call the resulting graph the~\emph{extended
graph}, and the vertices of $G$ its~\emph{rim vertices}. A cycle $C$ of $G$ together with the spokes joining a hub $u_i$ to the
vertices of $C$ forms a~\emph{wheel} with hub $u_i$ and~\emph{rim} $C$
(Figure~\ref{fig:overview:ordinary}).

The required decomposition of $G$ is equivalent to a decomposition of the
extended graph into wheels such that, for every $i\in[D/2]$, the rims of the
wheels with hub $u_i$ have the same multiset of lengths as the cycles of $F_i$.
Indeed, given an edge-decomposition of $G$ into $F_1,\ldots,F_{D/2}$, we turn
each cycle of the copy of $F_i$ into a wheel with hub $u_i$. Since this copy
covers every vertex of $G$ exactly once, every spoke at $u_i$ lies in exactly
one of these wheels. Conversely, in such a wheel decomposition, every spoke at
$u_i$ lies in exactly one wheel with hub $u_i$, so the rims of these wheels are
vertex-disjoint cycles covering $V(G)$. As they have the prescribed lengths,
they form a copy of $F_i$, and every edge of $G$ lies in exactly one rim.

Our methods work only with wheels of bounded size, but a prescribed factor may
contain~\emph{long} cycles, of length greater than a large constant, such as a
Hamilton cycle. Following Keevash and Staden, we choose vertex-disjoint paths
of a fixed length inside the long cycles and embed each of them between two
prescribed vertices of $G$. The~\emph{successor encoding} of Keevash and Staden
lets a wheel with a
closed rim represent a segment of such a path, which is again a path between
prescribed vertices (see Section~\ref{sec:writing:factor-overview}). The rest
of each long cycle is embedded greedily.

\paragraph{The two stages.}
Our proof has two main stages. First,
an \emph{approximate packing} finds edge-disjoint wheels that cover almost all
edges and spokes available to it. Second, after a greedy stage embeds most of
what remains of the factors, a~\emph{completion} stage decomposes the remaining
edges and spokes exactly into wheels of the same size. Before the first stage,
we assign the edges and spokes of the extended graph at random: most of them
to the approximate packing, and small proportions to the completion and to
neither.\footnote{In the full proof, after a small proportion of the factors
are embedded one at a time, the same random choice also distributes the
remaining edges of $G$ among classes of factors defined by their cycle lengths
(Section~\ref{sec:overview:assembly}).} The edges of $G$ are assigned
independently, with the same probabilities for all edges, and the spokes are
assigned at random at each hub, independently for different hubs
(Section~\ref{sec:overview:most-complement} gives the precise construction).
The edges and spokes assigned to the completion form a sparse
\emph{random completion subgraph} of the extended graph.\footnote{More
precisely, this subgraph omits the few edges assigned to the completion whose
ends are close in a sense made precise in
Section~\ref{sec:overview:most-complement}.} The approximate packing uses no
edge or spoke of this subgraph, and the second stage works on a graph close to
it. As this subgraph is random, we can estimate its properties in advance.

To find the approximate packing, we view each wheel as the set of its edges and
spokes. Edge-disjoint wheels then form a matching in the hypergraph whose
vertices are the edges and spokes and whose hyperedges are the wheels.
By hypergraph matching theorems going back to the nibble method of
R\"odl~\cite{Rodl1985}, a hypergraph with hyperedges of bounded size has a
matching covering almost all of its vertices if its hyperedges have nonnegative
weights with two properties: the hyperedges containing each vertex have total
weight close to one, and any two vertices lie together in hyperedges of small
total weight. We therefore first assign a nonnegative \emph{weight} to every wheel so that, for
every edge and every spoke available to the packing, the wheels containing it
have total weight close to one. For such a spoke $u_iv$, this means that the
wheels with hub $u_i$ cover the vertex $v$ about once, as a copy of $F_i$
should. Covering almost all vertices of this hypergraph could still leave
every spoke at one hub uncovered. We use a weighted form of a theorem of Ehard,
Glock and Joos~\cite{EGJ2020}, which also bounds the number of uncovered edges
and spokes at each vertex and hub.

The completion stage uses iterative
absorption~\cite{BarberEtAl2020Minimalist,BKLO2016,GlockThreshold2019,GlockEtAl2023Designs}.
It fixes a~\emph{vortex}, a sequence of nested sets of rim vertices and
hubs, each much smaller than the one before, and proceeds along it
by~\emph{cover-down steps}. Each cover-down step covers all remaining edges and spokes that
do not lie inside the next set, using an approximate packing and further wheels.
At the end, the remainder lies on a set of bounded size, so only boundedly many
remainders can occur. Right after the random completion subgraph is chosen, we set
aside inside it pairwise edge-disjoint \emph{absorbers}, one for each possible
remainder. The absorber for a remainder
is a graph of bounded size that decomposes into wheels both on its own and
together with that remainder. So, whichever remainder occurs, its union with all
the absorbers decomposes into wheels.

\paragraph{Working without typicality.}
In a typical graph, both stages can be carried out with existing tools. There,
for each fixed length, all edges lie in about the same number of cycles of that
length, and so do all vertices. Keevash and Staden therefore give the same
weight to all wheels of the same kind with the same
hub~\cite[Sections~6 and~7]{KeevashStaden2022}, and they obtain the
completion
from decomposition theorems~\cite[Theorems~3.1 and~3.3]{KeevashStaden2022} that
they deduce from a general theorem of Keevash~\cite{KeevashDesignsII2018}. Under
a minimum degree condition, neither approach works. Edges may lie in very
different numbers of cycles of a given length, and with equal weights the total
weight at an edge is proportional to this number. Moreover, the decomposition
theorems require all sets of up to a large constant number of vertices,
depending on the rim length, to have $\Omega(n)$ common neighbors. If
$D\le2n/3$, however, three vertices need not have any common neighbor. We
therefore construct both the weights and the completion directly from the
degree condition. We
set up the completion so that it needs $\Omega(n)$ common neighbors in $G$ only
for sets of at most $k$ vertices, where $k=4$ for triangles, $k=3$ for
$4$-cycles and $k=2$ otherwise. As $\delta_{C_3}\ge3/4$, $\delta_{C_4}\ge2/3$
and $\delta_{C_r}\ge1/2$ for every $r$ (Section~\ref{subsec:cycle_decomp}), our
degree condition gives these common neighbors, since any $k$ vertices of
degree at least $(1-1/k+\alpha)n$ have at least $k\alpha n$ common neighbors.

\paragraph{Weights for the approximate packings.}
A~\emph{wheel weighting} of an extended graph assigns a nonnegative weight to
every wheel. The~\emph{load} of an edge or a spoke is the total weight of the
wheels containing it, and a wheel weighting in which every load is exactly one
is a~\emph{fractional wheel decomposition}. Recall that the hypergraph
matching theorems above need loads close to one and small total weight on the
wheels containing any two given edges or spokes. Besides these two properties,
the weights used in the cover-down steps of the completion stage must not be
too small, since the corrections of
the loads described below decrease some of them. We therefore call a wheel weighting
$\omega$~\emph{balanced} on a family $\mathcal W$ of wheels with $q$ rim
vertices if $\omega(W)=\Theta(m^{1-q})$ for every $W\in\mathcal W$ and
$\omega(W)=0$ for every other wheel $W$, where $m$ is the number of rim
vertices of the extended graph. In all our applications, balanced weights keep
the loads bounded and give any two edges or spokes total weight
$O(1/m)$.\footnote{There the extended graph has $\Theta(m)$ hubs, so every
edge or spoke lies in $O(m^{q-1})$ wheels with $q$ rim vertices, and any two
edges or spokes lie together in $O(m^{q-2})$ of them.} Our main
new ingredient is a way to construct balanced wheel weightings without
typicality.

The approximate packing of the first stage needs a balanced wheel weighting
with loads close to one, and the approximate packing in each cover-down step
of the completion stage needs a balanced fractional wheel decomposition of the
graph that it packs (see \emph{Iterating the cover-down steps} below). We construct these weightings as
follows.

First, ignoring the hubs, we find weights on cycles and paths: for the first
stage in a regular spanning subgraph of $G$ that contains almost all edges of
$G$ (Section~\ref{sec:overview:assembly}), and for each cover-down step in the
subgraph that this regular graph induces on the rim vertices where the
cover-down step packs (Section~\ref{sec:overview:completion}).\footnote{These
are the vertices of the current set of the vortex outside the set after the
next one.} For short cycles of a given
length $r$, we take a balanced fractional $C_r$-decomposition
(Theorem~\ref{thm:four:dense-spread}, which we derive from a theorem of
Delcourt, Henderson, Lesgourgues and
Postle~\cite{DelcourtHendersonLesgourguesPostle2025}). This is a weighting of
the $r$-cycles in which every edge lies in $r$-cycles of total weight exactly
one and every $r$-cycle has weight $\Theta(m^{2-r})$, where $m$ is the number
of vertices of the graph in which we find these weights. For long cycles, recall
that, by the successor encoding mentioned earlier, each wheel used for these
cycles represents a segment of one of the paths chosen inside them, which is a path between prescribed vertices. For these
segments we construct new weightings of paths of a fixed length, in which
all paths have weights of the same order. Such
a weighting must meet two requirements. Every path must end at the vertex
prescribed for its start, and every edge must have the right load at each
position: as the first edge of a path, as the second edge, and so on. In a
regular graph, a random walk from a uniformly random vertex uses every edge
with the same probability at each step. But requiring it to end at the vertex
prescribed for its start can already bias its first edge. We meet both
requirements exactly by dividing the positions into three blocks of
consecutive positions (Sections~\ref{sec:overview:most-complement},
\ref{sec:writing:cyclic-fractional} and~\ref{sec:four:prescribed-loads}). On each block, rapid
mixing of random walks, as in Joos and K\"uhn~\cite{JK2022}, lets us prescribe, for any two vertices, the total weight of the paths
on the block from the first to the second. Brouwer's fixed-point theorem then
lets us choose these totals so that paths on the three blocks can be joined
into paths that end at the vertices prescribed for their starts.

Second, we turn these cycle and path weights into a wheel weighting: each
wheel receives the weight of
the cycle or path that it represents, multiplied by a number that depends on
its hub and its kind. As the graph in which we find the cycle and path weights
is regular, or nearly regular in the cover-down steps, the cycles of each
length through any vertex have about the same total weight, and so do the
paths. Hence these numbers can be chosen so that every edge and spoke
available to the packing has load close to one. For the first stage this
suffices, and the weighted hypergraph matching theorem
(Lemma~\ref{lem:new:weighted-resource-matching}) gives the approximate packing.

In each cover-down step, we turn the wheel weighting obtained in this way into
a fractional wheel decomposition of the graph that the cover-down step
packs. Such a decomposition exists only if every rim vertex satisfies a
divisibility condition on the numbers of edges and spokes of this graph
containing the vertex. For example, a wheel of a short cycle uses two edges and
one spoke at each of its rim vertices, so if only such wheels are used, every
rim vertex must lie in exactly twice as many edges of this graph as spokes. We
first delete a sparse subgraph so that the divisibility condition holds at
every rim vertex, and cover its edges later in the same cover-down step. We then correct the loads of the edges,
and afterwards those of the spokes without changing the edge loads, by adding
\emph{signed weightings} of the wheels, that is, weightings that may also take
negative values. They are small enough that all weights stay positive. For
short cycles, say of length $r$, a signed weighting can change the load of a
single edge $e$ without changing the load of any other edge
(Section~\ref{sec:overview:completion}).\footnote{In the graph that the
cover-down step packs, take a small subgraph containing $e$ and a hub joined by
spokes to all vertices of this subgraph. Giving each wheel with this hub the
difference of the weights of its rim in fractional $C_r$-decompositions of this
subgraph and of this subgraph without $e$ yields such a signed weighting.} For long cycles, no signed weighting can change the load
of a single edge alone, which is one of the main difficulties below. Finally, the weighted hypergraph matching theorem
converts the corrected weights into the approximate packing of the cover-down
step.

\paragraph{The main difficulties.}
Most of the length of the paper goes into the following four points, each
treated in Section~\ref{sec:writing:overview}.
\begin{itemize}
\item \emph{Wheels of different sizes}
(Section~\ref{sec:overview:most-complement}). At each hub $u_i$, the first
stage packs wheels of several sizes at once, as $F_i$ may have cycles of
several lengths. The rims of the packed wheels of short cycles with hub $u_i$
become cycles of the copy of $F_i$, so for each length $r$, the number of
these wheels whose rims are $r$-cycles must be close to a target that does not
exceed the number of $r$-cycles of $F_i$. Our weighted form
(Lemma~\ref{lem:new:weighted-resource-matching}) of the theorem of Ehard,
Glock and Joos~\cite{EGJ2020}, which concerns uniform hypergraphs, allows
hyperedges of different bounded sizes and controls how many hyperedges of
prescribed families the matching contains.
\item \emph{Corrections for long cycles}
(Section~\ref{sec:overview:completion}). The wheels of long cycles have directed rims, so in
every wheel weighting the rim loads form a~\emph{circulation}: at every
vertex, the load entering along rim edges equals the load leaving along
them. So adding a signed weighting of these wheels also changes the rim
loads by a circulation. Unlike for short cycles, no correction can therefore
change the load of one rim edge alone: a change at a rim edge from $x$ to $y$ must be
balanced by changes at other rim edges at $x$ and at $y$. We therefore correct all rim loads at once, using
weightings of directed cycles with prescribed loads
(Theorem~\ref{thm:capacity:marked-numerical}).
\item \emph{Cycle factors at hubs} (Section~\ref{sec:overview:completion}). A
hub $u_i$ outside the next set of the vortex is not treated in later
cover-down steps. So in the current cover-down step, once the spokes still at
$u_i$ join it only to vertices of the next set, they must be covered by wheels
with hub $u_i$. As each of these spokes lies in exactly one of these wheels,
their rims form a~\emph{cycle factor} on the vertices joined to $u_i$ by these
spokes, that is, vertex-disjoint cycles whose vertex sets partition this set
of vertices. The rim edges of
this factor must come from the part of the random completion subgraph inside the next
set that the current cover-down step has not used. This graph is sparse, so its
minimum degree is too small for minimum degree theorems on such factors, for
example that of K\"uhn and Osthus~\cite{KuhnOsthus2009Packings} on perfect
packings. By contrast, in
iterative absorption for triangle
decompositions~\cite{BarberEtAl2020Minimalist}, the remaining edges at a vertex
outside the next set are covered by triangles through the vertex using a
perfect matching on its remaining neighbors, which a minimum degree condition
gives (Section~\ref{sec:overview:completion}). We prove
by absorption that the required cycle factors exist, for the wheels of short
and of long cycles
(Lemmas~\ref{lem:simp:profile-factor} and~\ref{lem:new:bernoulli-factor}).
\item \emph{Iterating the cover-down steps}
(Section~\ref{sec:overview:completion}). Since $G$ need not be typical, the
cover-down steps rely on properties of the random completion subgraph, such as
its degrees and common neighborhoods, that we prove in advance. So, to iterate the cover-down steps along the vortex without
accumulating errors, the edges and spokes remaining inside the next set must
stay close to this subgraph on the next set, and hence each cover-down
step may use only few edges and spokes inside the next set at each vertex and
hub. As the edges and spokes that its approximate packing leaves uncovered are
then covered by wheels that use edges and spokes inside the next set, this
packing must leave very few of them uncovered at each vertex and hub. In
iterative absorption for dense graphs, as in~\cite{BarberEtAl2020Minimalist}, a
minimum degree condition gives approximate decompositions that leave as few
edges uncovered as required. The graphs that our cover-down steps pack are
sparse, as they are close to the random completion subgraph, and the wheel
weightings that we construct for them have loads only close to one. We
therefore correct these weightings so that every load is exactly one before
applying the weighted hypergraph matching theorem, as
described above (Part~\ref{part:completion}).
\end{itemize}

\paragraph{Further applications.}
Our methods also give a short proof of the graph case ($k=2$) of Joos and
K\"uhn's fractional cycle-decomposition theorem~\cite[Theorem~1.3]{JK2022}
(Section~\ref{sec:marked_cycle_weights}). We expect the path weightings with
prescribed endpoints of Section~\ref{sec:writing:cyclic-fractional} and the
fractional decompositions with prescribed edge loads of
Section~\ref{sec:four:prescribed-loads} to have further applications.

\begingroup
\let\subsection\frontsubsection
\clearpage
\section{Detailed overview of the proof of
Theorem~\ref{thm:new:prescribed-factor}}
\label{sec:writing:overview}

Let $G$ be the $D$-regular graph of Theorem~\ref{thm:new:prescribed-factor},
and let $V:=V(G)$ and $n:=|V|$. Recall that $D$ is even and
$D\ge(\delta_{\mathcal S}+\alpha)n$. Our aim is to partition
$E(G)$ into copies of the prescribed $2$-factors $F_1,\ldots,F_{D/2}$.
As in Section~\ref{sec:intro:proof-ideas}, we encode this as a decomposition
problem for an extended graph. From now on, we index the prescribed
factors by their hubs: for each prescribed factor we add a new vertex $u$,
called a \emph{hub}, and write $F_u$ for this factor.

We divide the factors into classes according to their cycle lengths.
The factors of classes with few members are embedded one at a time, and
those of each remaining class in three stages: the two main stages of
Section~\ref{sec:intro:proof-ideas} and a greedy stage between them. The
\emph{approximate packing} embeds most of each factor by edge-disjoint wheels.
The~\emph{greedy stage} then embeds what the packing leaves, except for the
cycles or paths reserved for completion. The~\emph{completion stage}
decomposes the rest of the extended graph into wheels, whose rims complete
these reserved parts of all factors of the class at once.

Our proof starts from that of Keevash and Staden~\cite{KeevashStaden2022}. We
use their wheel encoding, group the factors by cycle length as they do, and
follow the overall strategy of their \emph{successor encoding}, which represents
paths in long cycles by wheels of bounded size. Our three stages are modeled on
theirs. A special case of our completion appeared in the third author's
PhD thesis~\cite{Oviedo2024Thesis}, which this paper extends. The thesis
treats resolvable $C_r$-decompositions for sufficiently large $r$, that is,
the case where every prescribed factor is a $C_r$-factor.
Section~\ref{sec:four:relative-weights} and the beginnings of
Parts~\ref{part:covering-absorbers} and~\ref{part:completion} say where we
follow the thesis and where we depart from it.

Theorem~\ref{thm:new:prescribed-factor} assumes only that
$n\ge n_0(\alpha)$. For convenience, in this section we let $n_0$ depend also
on $\mathcal S$. A short argument in Section~\ref{sec:family:conclusion}
removes this dependence, since for fixed $\alpha$ it suffices to consider
finitely many sets $\mathcal S$.
Section~\ref{sec:overview:assembly} reduces the theorem to a statement about
a single class of prescribed factors.

\subsection{Reduction to one class and the order of the choices}
\label{sec:overview:assembly}

The completion stage completes all factors of a class simultaneously, by
decomposing an extended graph into wheels whose rims all have the same
length. Following Keevash and
Staden~\cite[Section~9.1]{KeevashStaden2022}, we therefore divide the
prescribed factors into classes according to their cycle lengths, relative to
a large constant $L_{\rm cut}$.
\phantomsection\label{gls:ordinary-and-long-classes-of-factors}%
A factor belongs to the \emph{long class} if at least $n/2$ of its
vertices lie in cycles longer than $L_{\rm cut}$. Otherwise some length
$r\le L_{\rm cut}$ accounts for at least $n/(2L_{\rm cut})$ of its
vertices, and the factor belongs to the \emph{ordinary class} indexed by
the least such $r$, which we denote by $r_*$. Such a factor may still
contain long cycles. In an ordinary class the rims used in the completion
stage are $r_*$-cycles, of which every factor has $\Omega(n)$, whereas in the
long class they encode paths of a fixed length cut from the long cycles
(Section~\ref{sec:overview:reserved}).

We call a class \emph{small} if it has fewer than a small constant times $n$
factors, where the constant is small enough that the total number $h$ of
factors in small classes is less than $\alpha n/500$.
Propositions~\ref{prop:family:ordinary-preparation}
and~\ref{prop:family:long-preparation}, which treat one class (see below),
assume that the class contains at least a fixed proportion of all factors, and
their constants depend on this proportion. Keevash and Staden embed
the factors of small classes one by one with the blow-up
lemma~\cite[Lemma~9.2]{KeevashStaden2022}. We also embed them one at a time
(Lemma~\ref{lem:family:single-copy}), and the graph $P$ that remains is
$D_0$-regular with $D_0:=D-2h\ge(\delta_{\mathcal S}+\alpha/2)n$. For each remaining class $a$, with
$m_a$ factors, we set $\varrho_a:=2m_a/D_0$, so that $\sum_a\varrho_a=1$.
Independently for each edge of $P$, we assign it to one class, choosing class
$a$ with probability $\varrho_a$, and let the \emph{class graph} $S^0_a$ be the
spanning subgraph of the edges assigned to $a$. Every vertex has expected
degree $\varrho_aD_0=2m_a$ in $S^0_a$, whereas a decomposition into $m_a$
spanning $2$-regular graphs requires a $2m_a$-regular graph, so we allow a
small proportion of the edges at each vertex to move between classes.

\paragraph{Preparation for one class.}
Informally, with probability close to one, copies of the factors of a class
decompose any spanning subgraph $S$ of $P$ that is regular of degree
twice the number of factors, is close to the random class graph $S^0$, agrees
with it on a small vertex set $I$ fixed in advance, and contains a bounded set
$A$ of edges set aside for the absorbers. Formally, consider one class, with factors $(F_u)_{u\in U}$ and class graph
$S^0$. Propositions~\ref{prop:family:ordinary-preparation} (ordinary
class) and~\ref{prop:family:long-preparation} (long class), the
\emph{preparation propositions}, state the following. There is a set
$I\subseteq V$ of at most $\epsilon n$ vertices, for a small constant
$\epsilon>0$, fixed before $S^0$ is sampled, such that with probability
at least $1-\chi-n^{-10}$ there is a set $A\subseteq E(S^0)$ of bounded
size for which every $2|U|$-regular spanning subgraph $S\subseteq P$
satisfying
\begin{equation}
 \Delta(S\triangle S^0)\le\xi n,\qquad
 S[I]=S^0[I],\qquad
 A\subseteq E(S)
 \label{eq:overview:preparation-conditions}
\end{equation}
has an edge-decomposition into copies of the factors $F_u$. Here $\xi>0$
is a small constant and $\chi>0$ is arbitrary. The vortex of
Section~\ref{sec:intro:proof-ideas} is a nested sequence of pairs, each
consisting of a set of vertices and a set of hubs, starting with $(V,U)$, and
$I$ is the vertex set of its second pair, the first after $(V,U)$. When the
completion starts, what remains of the extended graph must agree on this pair
with the random completion subgraph, and the second condition
in~\eqref{eq:overview:preparation-conditions} makes this possible inside $I$
(Section~\ref{sec:overview:rest-complement}). The set $A$ consists of the
edges of $G$ underlying the rims of the absorbers, which are used at the end
(Section~\ref{sec:overview:absorbers}).

\paragraph{The order of the choices.}
Lemma~\ref{lem:family:partition} provides, for all classes $a$ at once, graphs
$S_a$ that play the role of $S$ in~\eqref{eq:overview:preparation-conditions}. Suppose that sets $I^{(a)}\subseteq V$ of small total size are fixed
before sampling. With high probability, for all sets
$A_a\subseteq E(S^0_a)$ of bounded total size chosen after sampling, there is
a partition of $E(P)$ into $2m_a$-regular graphs $S_a$ such that each $S_a$
differs from $S^0_a$ by a graph of small maximum degree, contains $A_a$, and
agrees with $S^0_a$ inside every set $I^{(b)}$. As
in~\cite[Lemma~9.1]{KeevashStaden2022}, the proof uses local switchings, here
in a graph that need not be typical (Section~\ref{sec:family:partition}).

Since there are only boundedly many classes, with positive probability the
sampling satisfies the conclusions of all preparation propositions and of
Lemma~\ref{lem:family:partition} simultaneously. For such an outcome, applying
the lemma with the sets $I^{(a)}$ and $A_a$ supplied by the classes gives graphs $S_a$
satisfying~\eqref{eq:overview:preparation-conditions}. So every $S_a$
decomposes into the factors of its class, and together with the copies
embedded for the small classes this partitions $E(G)$.

The sets $I^{(a)}$ are thus fixed before sampling, the sets $A_a$ after
sampling, and the regular graphs $S_a$ only at the end. This reverses the
order of Keevash and Staden~\cite[Section~9]{KeevashStaden2022}, who first
partition the given typical digraph into regular typical digraphs and then
embed the factors within those digraphs. The completion, and in particular
the choice of the absorbers, relies on estimates for the random completion subgraphs of
the classes (Section~\ref{sec:overview:completion}), and these subgraphs are known right after sampling. So we choose
the absorbers inside them at that point, before the graphs $S_a$ are known. This
is why the preparation
propositions are stated for every $2|U|$-regular spanning subgraph $S$ of $P$
satisfying~\eqref{eq:overview:preparation-conditions}, and not for one graph
known in advance.

The rest of this section outlines the proofs of the preparation
propositions. We fix one class, with factors $(F_u)_{u\in U}$, class
graph $S^0$ and set $I$, and we write $S$ for a $2|U|$-regular spanning
subgraph of $P$ satisfying~\eqref{eq:overview:preparation-conditions}.

\subsection{What is left for completion at a hub}
\label{sec:overview:reserved}

We use the index set $U$ of the class as the set of hubs, disjoint from
$V$. More generally than in Section~\ref{sec:intro:proof-ideas}, an
\emph{extended graph} $(V,U,R,H)$ consists of a simple graph $R$
on $V$, whose vertices are the rim vertices and whose edges are
\emph{rim edges}, and a simple bipartite graph
$H$ with parts $V,U$, whose edges are the spokes. Its vertex set is $V\cup U$,
and its edges are the rim edges and the spokes. An
\emph{$r$-wheel} consists of an $r$-cycle in $R$, called its rim, a hub
$u$, and the $r$ spokes joining $u$ to the rim vertices
(see Figure~\ref{fig:overview:ordinary} for $r=4$). It uses two rim edges
and one spoke at each of its rim vertices, and $r$ spokes at its hub. Hence
an extended graph with an $r$-wheel decomposition satisfies the following
necessary divisibility conditions, and we call such an extended graph
\emph{$r$-wheel-divisible}:
\begin{equation}
 d_R(v)=2d_H(v)\quad(v\in V),\qquad
 r\mid d_H(u)\quad(u\in U).
 \label{eq:overview:ordinary-divisibility}
\end{equation}

\paragraph{Reserving cycles in an ordinary class.}
In an ordinary class, we fix before sampling, for every $u\in U$, the
same number $k_*$ of cycle components of $F_u$ of length $r_*$, which we
call \emph{reserved}. Together they cover a small proportion of the
vertices.
\phantomsection\label{gls:complement-of-a-prescribed-factor}%
Let $F_u^\circ$, the \emph{unreserved part} of $F_u$, be the union of the
cycle components of $F_u$ that we have not reserved for completion. We
embed the unreserved parts first, edge-disjointly in $S$, and the
reserved cycles last. Let $R$ consist of the edges of $S$ not used by
the embedded copies of the graphs $F_u^\circ$, and join $v$ to $u$ in
$H$ precisely when the embedding of $F_u^\circ$ does not use $v$. Then
$(V,U,R,H)$ is automatically $r_*$-wheel-divisible. Indeed, since each
$F_u^\circ$ is a union of cycles, its embedding uses either two
edges or no edge of $S$ at each vertex, and $S$ is $2|U|$-regular, so
$d_R(v)=2|U|-2(|U|-d_H(v))=2d_H(v)$ for every $v\in V$. Moreover,
$d_H(u)=r_*k_*$ is the number of vertices
of the reserved cycles. Conversely, in an $r_*$-wheel decomposition of
$(V,U,R,H)$ the rims at $u$ are $k_*$ vertex-disjoint $r_*$-cycles
covering exactly the vertices that the embedding of $F_u^\circ$ leaves
unused, so they complete a copy of $F_u$. It remains for the packing and the
greedy stage to give $(V,U,R,H)$ the further properties under which an
$r_*$-wheel decomposition can be found
(Section~\ref{sec:overview:rest-complement}). One of these properties is that
$(V,U,R,H)$ is close to the random completion subgraph, so we take $d_H(u)=r_*k_*$ to
be the expected number of spokes at $u$ in this subgraph, which is the
same for every hub (Section~\ref{sec:family:ordinary-preparation}).

\paragraph{Reserving paths in the long class.}
\phantomsection\label{sec:writing:factor-overview}%
A factor in the long class may have no cycle of bounded length, whereas
the completion stage works only with wheels of bounded size. We therefore
reserve, inside the cycles of $F_u$ longer than $L_{\rm cut}$,
vertex-disjoint paths of a fixed length $cd$, for constants $c$ and $d$. Unlike the reserved cycles of an
ordinary class, these paths are not fixed before sampling, as their number at
each hub depends on the sampling (see the paragraph on successor intervals
below). We choose them only after the approximate packing
(Section~\ref{sec:overview:most-complement}).
Each of them will be completed
by $d$ marked wheels (defined below), each representing a segment of length
$c$.
\phantomsection\label{gls:complement-of-a-prescribed-factor:long}%
Here the unreserved part $F_u^\circ$ is obtained from
$F_u$ by deleting the edges and internal vertices of the reserved paths, so
both endpoints of each path remain in $F_u^\circ$. These endpoints receive
prescribed images, described below, and $F_u^\circ$ is embedded with these
images. Completion
must then join each pair of prescribed images by a path of length $cd$ whose
internal vertices avoid the image of $F_u^\circ$. Paths at the same hub must
be vertex-disjoint, and paths at different hubs edge-disjoint. We represent such paths by wheels of
bounded size with the successor encoding of Keevash and
Staden~\cite{KeevashStaden2022}, modified as described below and in
Sections~\ref{sec:overview:most-complement}
and~\ref{sec:overview:rest-complement}.

\paragraph{The successor encoding.}
In the long class, the completion stage uses wheels with closed directed
rims, in which
every rim vertex has one incoming and one outgoing arc. As for $r$-wheels,
the necessary divisibility conditions then concern only the degrees at
each vertex and hub (see~\eqref{eq:overview:marked-divisibility} below). To let such a wheel
represent a path, Keevash and Staden \emph{twist} one arc of the rim: it
ends at a rim vertex $x$, but represents an edge to the successor of
$x$ (Figure~\ref{fig:overview:successor}). They take successors with
respect to a cyclic order of $V$. Since our completion proceeds along a
vortex, we instead take $\pi(x)$ as the successor of $x$, where $\pi$ is a
permutation of $V$ fixed before sampling. Its cycles are longer than $10d$, and
it maps every vertex set of the vortex onto itself, so that the encoding
restricts to each of these sets (Section~\ref{sec:overview:completion}). We
write $\operatorname{dist}_\pi(x,y)$ for the least $|k|$ with
$\pi^k(x)=y$, or $\infty$ if there is none, and call it the
\emph{$\pi$-distance} of $x$ and $y$. A set of vertices is
\emph{$(3d,\pi)$-separated} if its elements are at pairwise $\pi$-distance
greater than $3d$.

Rim arcs are directed, and both rim arcs and spokes carry a type, $0$ or
$K$ (Keevash and Staden call these types colors). An arc of type $0$
represents the edge between its ends, and an arc of type $K$ is twisted. The
\emph{physical image}, or \emph{physical edge}, of a typed arc is given
by
\begin{equation}
 (x\to y,0)\longmapsto\{x,y\}\quad(x\ne y),\qquad
 (x\to y,K)\longmapsto\{x,\pi(y)\}\quad(x\ne y,\ x\ne\pi(y)),
 \label{eq:overview:physical-image}
\end{equation}
and the arc represents an edge $e$ of $G$ if its physical image is $e$.
A \emph{typed extended graph} $(V,U,R^0,R^K,H^0,H^K)$ consists of digraphs
$R^0$ and $R^K$ on $V$, whose arcs are the rim arcs of types $0$ and $K$,
and edge-disjoint bipartite graphs $H^0$ and $H^K$ with parts $V$ and $U$,
whose edges are the spokes of types $0$ and $K$. We write
$R:=R^0\mathbin{\dot\cup}R^K$ and
$H:=H^0\mathbin{\dot\cup}H^K$. We call typed arcs, and the typed graphs
they form, \emph{auxiliary}, to distinguish them from their physical edges.
A typed extended graph is \emph{physically injective} if distinct arcs have
distinct physical edges.

For distinct $x,x_1,\ldots,x_{c-1}\in V$ and $u\in U$, a \emph{marked
$c$-wheel} consists of the type-$0$ arcs
$x\to x_1\to\cdots\to x_{c-1}$, the type-$K$ arc $x_{c-1}\to x$, the
type-$K$ spoke $xu$, called its \emph{marked spoke}, and the type-$0$
spokes $x_1u,\ldots,x_{c-1}u$, where the $c$ rim arcs have pairwise distinct
physical images. The vertex $x$ is its \emph{marked head}. In our
applications these images are edges of $G$, and
by~\eqref{eq:overview:physical-image} they form the walk
$x,x_1,\ldots,x_{c-1},\pi(x)$ in $G$, which is a path of length $c$
whenever $\pi(x)\notin\{x_1,\ldots,x_{c-1}\}$. The wheel then represents a
path segment from $x$ to $\pi(x)$, although its auxiliary rim is closed, and
its marked spoke records the starting vertex $x$. An \emph{unmarked $r$-wheel} consists
of a directed $r$-cycle in $R^0$, a hub $u$, and the $r$ spokes of $H^0$
joining $u$ to the vertices of the cycle. We call the $r$-wheels of
extended graphs $(V,U,R,H)$ \emph{ordinary}, to distinguish them from the
wheels of typed extended graphs. A family of marked $c$-wheels in a typed
extended graph is a \emph{decomposition} of it if their physical rim edges
and spokes partition those of the graph. The packing uses unmarked wheels
for whole cycles and marked wheels for path segments, in both kinds of class,
whereas the completion uses ordinary $r_*$-wheels in an ordinary class and
marked $c$-wheels in the long class. Unmarked and ordinary wheels are the
wheels of short cycles in Section~\ref{sec:intro:proof-ideas}, and marked
wheels are those of long cycles.

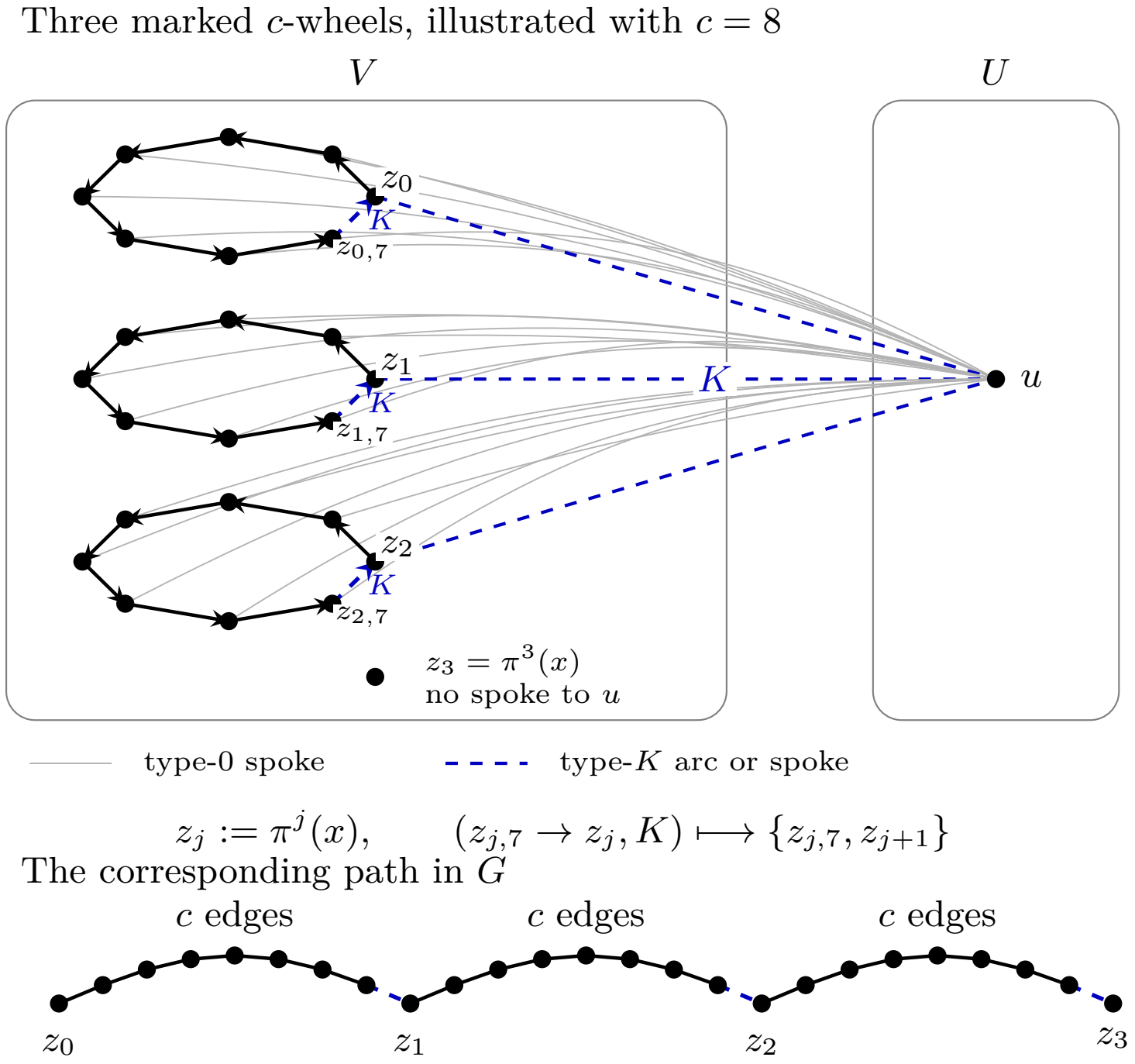
\begin{figure}[htbp]
\centering
\begin{tikzpicture}[x=1cm,y=.82cm,>=stealth,font=\small,
 v/.style={circle,fill=black,inner sep=1.55pt},
 rim/.style={->,line width=.85pt},
 spoke/.style={gray!60,line width=.35pt},
 markedrim/.style={->,blue!75!black,dashed,line width=1pt},
 markedspoke/.style={blue!75!black,dashed,line width=.8pt}]
\draw[rounded corners=7pt,gray] (-5.25,-3.55) rectangle (.9,2.9);
\draw[rounded corners=7pt,gray] (2.15,-3.55) rectangle (4.25,2.9);
\node at (-2.2,3.2) {$V$};
\node at (3.2,3.2) {$U$};
\node[anchor=west] at (-5.25,3.7) {Three marked $c$-wheels, illustrated with $c=8$};
\coordinate (hub) at (3.2,0);
\foreach \j/\yy in {0/1.9,1/0,2/-1.9} {
 \foreach \k in {0,...,7} {
  \coordinate (a\j\k) at ({-3.35+1.25*cos(45*\k)},{\yy+.62*sin(45*\k)});
 }
}
\foreach \j in {0,1,2} {
 \foreach \k in {1,...,7} {
  \draw[spoke] (a\j\k) to[bend left={3+2*\k}] (hub);
 }
 \draw[markedspoke] (a\j0)--(hub);
}
\foreach \j in {0,1,2} {
 \foreach \k [evaluate=\k as \next using int(\k+1)] in {0,...,6} {
  \draw[rim] (a\j\k)--(a\j\next);
 }
 \draw[markedrim] (a\j7)--node[right,pos=.45,font=\scriptsize] {$K$}(a\j0);
 \foreach \k in {0,...,7} {\node[v] at (a\j\k) {};}
 \node[anchor=south west,fill=white,inner sep=1pt] at (a\j0) {$z_\j$};
 \node[below right,font=\scriptsize,fill=white,inner sep=.5pt] at (a\j7) {$z_{\j,7}$};
}
\node[v,label=right:$u$] at (hub) {};
\node[blue!75!black,fill=white,inner sep=1pt] at (.8,0) {$K$};
\node[v] (terminal) at (-2.1,-3.1) {};
\node[anchor=west,font=\scriptsize,align=left] at (-1.8,-3.1) {$z_3=\pi^3(x)$\\no spoke to $u$};
\draw[spoke] (-5.05,-4)--(-4.35,-4);
\node[anchor=west,font=\scriptsize] at (-4.2,-4) {type-$0$ spoke};
\draw[markedspoke] (-1.5,-4)--(-.8,-4);
\node[anchor=west,font=\scriptsize] at (-.65,-4) {type-$K$ arc or spoke};
\node at (-.5,-4.7) {$z_j:=\pi^j(x),\qquad
 (z_{j,7}\to z_j,K)\longmapsto\{z_{j,7},z_{j+1}\}$};
\node[anchor=west] at (-5.25,-5.15) {The corresponding path in $G$};
\foreach \j in {0,1,2} {
 \foreach \k in {0,...,8} {
  \coordinate (p\j\k) at ({-4.8+3.0*\j+3.0*\k/8},{-6.5+.5*sin(180*\k/8)});
 }
 \foreach \k [evaluate=\k as \next using int(\k+1)] in {0,...,6} {
  \draw[line width=.85pt] (p\j\k)--(p\j\next);
 }
 \draw[blue!75!black,dashed,line width=1pt] (p\j7)--(p\j8);
 \foreach \k in {0,...,7} {\node[v] at (p\j\k) {};}
 \node[below=4pt] at (p\j0) {$z_\j$};
 \node at ({-3.3+3.0*\j},-5.6) {$c$ edges};
}
\node[v,label=below:$z_3$] at (p28) {};
\end{tikzpicture}
\caption{Successor encoding by three marked $c$-wheels at $u$, drawn
with $c=8$ and $d=3$, where $z_j:=\pi^j(x)$. The type-$K$ arc of the
wheel with marked head $z_j$ ends at $z_j$ but represents an edge to
$z_{j+1}$ in $G$, so the three segments form a path of length $3c$ in $G$
(below). The endpoint $z_3$ of the path has no spoke to $u$.}
\label{fig:overview:successor}
\end{figure}

\paragraph{Successor intervals.}
For $a\in V$, we call $I_a:=\{a,\pi(a),\ldots,\pi^{d-1}(a)\}$ a
\emph{successor interval} and $I_a\cup\{\pi^d(a)\}$ its
\emph{extended interval}. For completion in the
long class, the sampling in Section~\ref{sec:overview:most-complement} assigns
to each hub $u$ a family of successor intervals whose extended intervals are
pairwise disjoint. The type-$K$ spokes at $u$ join
$u$ to the vertices of its intervals, and the type-$0$ spokes avoid the
extended intervals. In particular,
\begin{equation}
 N_{H^0}(u)\cap\pi\bigl(N_{H^K}(u)\bigr)=\varnothing
 \qquad(u\in U).
 \label{eq:overview:successor-disjointness}
\end{equation}
In a marked $c$-wheel decomposition of a physically injective typed
extended graph with these spokes, every vertex of an interval at $u$ is the
marked head of exactly one wheel at $u$. The other rim vertices of these wheels
have type-$0$ spokes to $u$, so they lie in no interval at $u$ and,
by~\eqref{eq:overview:successor-disjointness}, none of them is $\pi^d(a)$ for
an interval $I_a$ at $u$. Hence, for each interval $I_a$ at $u$, the $d$ wheels
with marked heads $a,\ldots,\pi^{d-1}(a)$ represent a path of length $cd$ from
$a$ to $\pi^d(a)$. These paths are vertex-disjoint at each hub and use
distinct physical edges (Lemma~\ref{lem:reconstruction:paths} and
Figure~\ref{fig:overview:successor}). Accordingly, $F_u$ has
one reserved path for each interval $I_a$ assigned to $u$ for completion,
with endpoint images $a$ and $\pi^d(a)$, and the other vertices of the
completed paths at $u$ must lie outside the image of $F_u^\circ$.

\paragraph{Marked divisibility.}
A marked $c$-wheel uses one incoming arc, one outgoing arc and one spoke
at each of its rim vertices. Its type-$K$ arc ends at the marked head,
which is the endpoint of its type-$K$ spoke, and its hub has one type-$K$
spoke and $c-1$ type-$0$ spokes. Hence a physically injective typed extended
graph with a marked $c$-wheel decomposition satisfies the following necessary
divisibility conditions, and we call such a graph
\emph{marked $c$-wheel-divisible}:
\begin{equation}
 d^+_R(v)=d^-_R(v)=d_H(v),\quad
 d^-_{R^K}(v)=d_{H^K}(v)\quad(v\in V),\qquad
 d_{H^0}(u)=(c-1)\,d_{H^K}(u)\quad(u\in U).
 \label{eq:overview:marked-divisibility}
\end{equation}
Unlike~\eqref{eq:overview:ordinary-divisibility} in an ordinary class,
the identities at the vertices $v\in V$ do not follow from the regularity of
$S$, so the directions
and types given to the edges of $S$ must be adjusted
(Section~\ref{sec:overview:rest-complement}). We write \emph{divisible} for
$r_*$-wheel-divisible in an ordinary class and for marked $c$-wheel-divisible
in the long class.

\subsection{From weights to the approximate packing}
\label{sec:overview:most-complement}

The approximate packing is given by an almost perfect matching in a
hypergraph whose hyperedges correspond to wheels, obtained from a balanced
wheel weighting with loads close to one (Section~\ref{sec:intro:proof-ideas}).
This packing must embed all but a small proportion of each unreserved part and
leave few of the edges and spokes assigned to the packing (see below) unused at
any vertex or hub. These bounds control how far the extended graph left for
the completion is from the random completion subgraph, and how much the
greedy stage must embed.

\paragraph{Sampling the edges and spokes of the class.}
The permutation $\pi$ and the vortex are fixed before sampling. We write
$(I,J)$ for the second pair of the vortex, so that $J\subseteq U$ is a small
set of hubs and $\pi(I)=I$ (Section~\ref{sec:overview:completion}). Before the
three stages, independently for each edge of $P$, a random choice gives it one
state, completion, packing, unassigned or another class, with probabilities
that are the same for all edges. The edges in the first
three states form $S^0$, as in Section~\ref{sec:overview:assembly}. Every
edge of $S^0$ also receives a uniformly random direction, and in the long
class an edge assigned to completion or packing also receives a type in
$\{0,K\}$. Every pair $vu\in V\times U$ also receives one state, through the
construction of intervals described below: it
becomes a completion spoke, a packing spoke, or neither, in which case it is
unassigned. The type-$K$
spokes at $u$ join $u$ to the vertices of the successor intervals chosen
at $u$ for packing and, in the long class, for completion, which we call
\emph{packing intervals} and \emph{completion intervals}.
The completion spokes, together with the completion edges whose ends are
$(3d,\pi)$-separated, form the random completion subgraph $\mathcal B$ of
Section~\ref{sec:intro:proof-ideas}.\footnote{In the long class, the ends
are those of the auxiliary arc that represents the edge. Other edges cannot lie
on the rim of any wheel that we use, since these wheels have
$(3d,\pi)$-separated rim vertices (see the next paragraph).} As $\mathcal B$ is disjoint from the edges and
spokes sampled for packing, the approximate packing leaves it intact, and
the greedy stage changes it only slightly
(Section~\ref{sec:overview:rest-complement}).

The successor intervals at each hub are chosen by a construction related to
the Intervals algorithm of Keevash and Staden~\cite{KeevashStaden2022}.
Unlike theirs, our construction uses intervals of a single length, lets the
intervals at a hub start at any vertex, and discards no interval. It gives
each pair $vu$ each state with a probability that depends only on the hub $u$
and the state. The states of the
pairs $vu$ at $u$, for the vertices $v$ of a $(3d,\pi)$-separated set, are
independent, as are the states at different hubs
(Section~\ref{sec:four:local-intervals}). For this reason, the rim
vertices of every wheel considered in the packing and in the estimates for
$\mathcal B$ are required to be $(3d,\pi)$-separated: all spokes of such a wheel are
then present independently, and independently of its rim edges. In the long
class, keeping all intervals can leave an imbalance of in- and outdegrees,
which
Section~\ref{sec:overview:rest-complement} repairs.

\paragraph{What the packing embeds at a hub.}
At each hub $u$, we choose the lengths $r\le L_{\rm ord}$ for which the
unreserved $r$-cycle components of $F_u$ cover at least a fixed small fraction
of the vertices, where $L_{\rm ord}$ is a large constant, equal to
$L_{\rm cut}$ in the long class. Each unmarked wheel at $u$ that the packing
selects embeds one whole such component. If the cycles of $F_u$ longer than
$L_{\rm ord}$ cover at
least a fixed small fraction of its vertices, one path of length $cd$ inside
them is later assigned to each packing interval at $u$, and each selected marked
$c$-wheel at $u$ embeds one of the $d$ segments of such a path. Everything
else in $F_u^\circ$ is left for the greedy stage. Since in an ordinary class
the cycles of a factor longer than $L_{\rm ord}$ may also cover such a fraction
of its vertices, marked wheels are used for packing in both kinds of class.

\paragraph{Candidate wheels.}
We fix the wheel weights before sampling, so that their loads after sampling
can be estimated by concentration (see below). The wheels that may be used are
therefore also fixed before sampling. We call them
\emph{candidate wheels}: at each hub, unmarked wheels of the lengths chosen
there for whole cycles and, when the packing targets path segments there,
marked $c$-wheels, with $(3d,\pi)$-separated rim vertices and physical rim
edges in $P$.\footnote{In an ordinary class, an edge sampled for packing
has no type and may be represented by an arc of type $0$ or $K$ in either
direction, so we also require the ends of each physical rim edge of a candidate
wheel to be at $\pi$-distance greater than $3d+2$, which makes the ends of each
such arc $(3d,\pi)$-separated.} At a hub where the length $r$ is chosen, each $r$-cycle
of $P$ satisfying these conditions gives one unmarked candidate wheel for each
choice of its starting vertex and direction of traversal, whereas the rim of a
marked $c$-wheel already has a starting vertex, its marked head, and a
direction, given by its arcs. The packing is a matching in a hypergraph
$\mathcal H$ whose vertices are the packing spokes and the physical packing
edges of $S$ that satisfy the same separation condition as the rim edges of
$\mathcal B$, strengthened in an ordinary class as for candidate wheels
(Sections~\ref{sec:family:ordinary-preparation}
and~\ref{sec:family:long-preparation}). A candidate wheel gives a hyperedge, consisting of its
physical rim edges and spokes, if its physical rim edges are vertices of
$\mathcal H$, its spokes are packing spokes, and the sampled directions and
types agree with those of the wheel. A matching gives wheels with pairwise disjoint physical rim edges and
spokes.

\paragraph{Load and codegree conditions.}
We apply the matching theorem of Ehard, Glock and
Joos~\cite{EGJ2020} in the weighted form of
Lemma~\ref{lem:new:weighted-resource-matching}, which allows hyperedges of
different bounded sizes: a wheel with $q$ rim vertices gives a hyperedge with
$2q$ elements. The \emph{load} of an
element of $V(\mathcal H)$ is the total weight of the hyperedges
containing it. The theorem requires a weighting $\omega$ of the
hyperedges such that
\begin{equation}
 \sum_{W\ni e}\omega(W)=1\pm\eta,\qquad
 \sum_{W\ni e,f}\omega(W)\le C/n
 \qquad(e\ne f\in V(\mathcal H)),
 \label{eq:overview:load-conditions}
\end{equation}
where $C$ is a constant and $\eta$ is sufficiently small. The theorem then
gives a matching that covers all but a small proportion of each of
polynomially many prescribed sets of $\Omega(n)$ vertices of $\mathcal H$ and
contains, from each of polynomially many prescribed families of hyperedges of
total weight $\Omega(n)$, a number of hyperedges that differs from this total
weight by a small proportion. So
this matching leaves few packing edges and spokes uncovered at every vertex
and hub, and, at each hub $u$ and for each length $r$ chosen at $u$ for whole
cycles, it contains close to the number of unmarked $r$-wheels with hub $u$
that the packing targets (the targets are fixed below).

We build the weights from
weightings of cycles and paths in $P$ in which every cycle or path that
gives wheels with $q$ rim vertices has weight of order $n^{2-q}$. Lifting
them to the hubs, as described below, gives each such candidate wheel a
weight of order $n^{1-q}$, so the resulting wheel weighting is balanced in the
sense of Section~\ref{sec:intro:proof-ideas}. As counted in
Section~\ref{sec:intro:proof-ideas}, any two distinct elements of
$V(\mathcal H)$ lie together in only $O(n^{q-2})$ candidate wheels with $q$ rim
vertices, which gives the codegree bound
in~\eqref{eq:overview:load-conditions}. The weights of
all candidate wheels are fixed before sampling, whereas which candidate wheels
give hyperedges depends on the sampling and on $S$.

\paragraph{Weights for cycles.}
For each length $r$ used for unmarked wheels,
Theorem~\ref{thm:four:dense-spread} gives a balanced fractional
$C_r$-decomposition of $P$, in which every $r$-cycle has weight of order
$n^{2-r}$. We derive it from Theorem~2.12 of Delcourt, Henderson, Lesgourgues
and Postle~\cite{DelcourtHendersonLesgourguesPostle2025} and the inequality
$\delta^*_{C_r}\le\delta_{C_r}$
(Theorem~\ref{thm:four:cycle-fractional-threshold}), where $\delta^*_{C_r}$ is
the minimum degree threshold for fractional $C_r$-decompositions, which involves
no divisibility condition.

\paragraph{Weights for marked wheels.}
Marked wheels require the new construction outlined in
Section~\ref{sec:intro:proof-ideas}. We seek weights on the paths
$x_0,x_1,\ldots,x_{c-1},\pi(x_0)$ in $P$ such that $x_0,\ldots,x_{c-1}$ are
$(3d,\pi)$-separated. When the rim of a marked $c$-wheel represents such a
path, $x_0$ is its marked head. We work in the layered graph formed by
one copy of the vertex set for each of the $c$ positions of the path.
Consecutive copies
are joined by the edges of $P$, and a vertex $x$ of the last copy is joined to
a vertex $y$ of the first precisely when $x\pi(y)\in E(P)$. So the cycles
meeting each copy once correspond to the walks $x_0,x_1,\ldots,x_{c-1},\pi(x_0)$
in $P$. We prescribe loads close to one on the edges of this layered graph.
As for the rim loads in Section~\ref{sec:intro:proof-ideas}, they must form a
circulation: at each vertex, the sum towards the preceding copy equals the sum
towards the next. The paths must also meet the two requirements of
Section~\ref{sec:intro:proof-ideas}: each ends at the vertex prescribed for
its start, here $\pi(x_0)$, and every edge receives its prescribed load at
each position. We meet both requirements with the three blocks of positions
described in Section~\ref{sec:intro:proof-ideas}, using Brouwer's fixed-point
theorem in the form of Theorem~\ref{thm:prelim:brouwer}. The three blocks
require $c$ to be large, so that each block has enough positions for random
walks in the layered graph to mix. The resulting
weighting gives every edge of the layered graph exactly its prescribed load
(Theorem~\ref{thm:four:long-capacities}). We then discard the walks for which
$x_0,\ldots,x_{c-1}$ are not $(3d,\pi)$-separated. This lowers the load of
each edge of the layered graph whose two ends are at $\pi$-distance greater
than $3d$ by only $O(1/n)$, and since the cycles of $\pi$ are
longer than $10d$, the remaining walks are paths. The weighting of the
remaining paths
(Theorem~\ref{thm:four:successor-kernel}) gives each of them a weight of order $n^{2-c}$ with the following properties
at each of the $c$ positions, up to errors that can be made arbitrarily small.
The paths through each vertex have total weight
$D_0$, where $P$ is $D_0$-regular, and every edge of $P$ has load
one in each direction
in which the auxiliary arc that represents it there has $(3d,\pi)$-separated
ends. When the paths are lifted to wheels (see
below), the totals at the vertices give the spoke loads, and the edge loads
give the rim loads. Theorem~\ref{thm:four:successor-kernel} requires only
a nearly regular graph with minimum degree above half its
order by a fixed fraction, so it also covers the graphs that $P$ induces on
each set of the vortex and on such a set without the next set or without the
set after the next one, as the completion requires.

\paragraph{From cycle and path weights to a packing.}
Each traversal of an $r$-cycle, given by a starting vertex and a direction,
receives the weight of the cycle. For each kind of wheel and each length, we
keep only the traversals and paths that correspond to candidate wheels.
Discarding the others changes the load of each directed edge at each
position where candidate wheels can use it, and the total weight at each
vertex, only by a factor
$1+O(1/n)$ (Sections~\ref{sec:family:ordinary-preparation}
and~\ref{sec:family:long-preparation}). At each hub $u$, we then lift these
weights to the candidate wheels, scaling them to account for the sampling
probabilities and, for
unmarked wheels, for the numbers of cycles that the packing targets at $u$,
as in Keevash and
Staden~\cite[Sections~6 and~7]{KeevashStaden2022}. For marked wheels, the
number of segments targeted at $u$ enters through the probability of a
type-$K$ packing spoke at $u$. The sampling probabilities are chosen so that,
with $S^0$ in place of $S$, every packing spoke and every physical packing edge
that satisfies the separation condition for the vertices of
$\mathcal H$ has expected load close to one, conditional on its sampled
state.

There is a sampling event of probability close to one on which,
simultaneously for every $2|U|$-regular spanning subgraph $S$ of $P$
satisfying the conditions~\eqref{eq:overview:preparation-conditions} of
Section~\ref{sec:overview:assembly}, the loads
satisfy~\eqref{eq:overview:load-conditions} and, at each hub and
for each length $r$ chosen there for whole cycles, the total weight of the
hyperedges given by unmarked candidate wheels of length $r$ is close to its
target. Indeed, concentration gives these estimates with $S^0$ in place of $S$,
replacing $S^0$ by $S$ changes few edges at each vertex, and in the long class balancing the
orientation of $S$
(Section~\ref{sec:overview:rest-complement}) reverses no packing edge. For the
given $S$, Lemma~\ref{lem:new:weighted-resource-matching} then rounds the
weights of the
hyperedges to a matching, and we assign the rims of the selected unmarked $r$-wheels
at $u$ to distinct unreserved $r$-cycle components of $F_u$. In this stage,
unlike in the cover-down steps (Section~\ref{sec:overview:completion}), loads
within $1\pm\eta$ suffice, since $\eta$ may be chosen after the required
bound on the uncovered edges at each vertex.

We also choose the probabilities so that each pair $vu$ is unassigned with
probability of order $\nu$, for a small $\nu>0$. Moreover, they ensure that, at
each hub $u$, the packing targets slightly fewer cycles of each chosen length than
$F_u^\circ$ contains, and that the paths of length $cd$ chosen at $u$ after the
packing (see below) use slightly fewer edges than the cycles of $F_u$ longer
than $L_{\rm ord}$ contain. On the sampling event above,
for every $S$ satisfying~\eqref{eq:overview:preparation-conditions}, the
packing can be chosen so that the subgraph of each $F_u^\circ$ still to be
embedded spans $\Theta(\nu n)$ vertices, which leaves room for the images
that the greedy stage must prescribe.

After the packing, at each hub $u$ we choose, inside the cycles of $F_u$
longer than $L_{\rm ord}$, the path of length $cd$ assigned to each packing interval, together
with any paths reserved for completion, so that they remain vertex-disjoint in
$F_u$ even after each is extended by two edges at each end. This ensures that
no two vertices with prescribed images are adjacent
(Section~\ref{sec:overview:rest-complement}). We give each cycle of $F_u$
a cyclic orientation. For a packing interval
$I_a$ at $u$, let $y_0\cdots y_{cd}$ be its assigned path, read in this
orientation, and prescribe $y_{cj}\mapsto\pi^j(a)$ for $0\le j\le d$. A
selected wheel with marked spoke $\pi^j(a)u$, whose rim represents a path
from $\pi^j(a)$ to $\pi^{j+1}(a)$ as in Keevash and
Staden~\cite[proof of Lemma~7.1]{KeevashStaden2022}, then embeds the segment from
$y_{cj}$ to $y_{c(j+1)}$, and an unselected segment is embedded in the
greedy stage. As for the completed paths in Section~\ref{sec:overview:reserved},
the wheels of the packing at a hub use distinct spokes, so the selected
segments at a hub
avoid the unmarked cycles packed there and meet one another only at the shared
endpoints of consecutive segments.

\subsection{From the packing to a completion host}
\label{sec:overview:rest-complement}

\paragraph{Completion hosts.}
Since $P$ need not be typical, the completion relies on estimates that we prove
for the random completion subgraph $\mathcal B$ (Section~\ref{sec:overview:completion}), so
the hypotheses of Propositions~\ref{prop:completion:ordinary-construction}
and~\ref{prop:completion:marked-construction} below compare the extended graph
to be decomposed with $\mathcal B$.
A \emph{completion host} is an extended graph on $V\cup U$ whose rim
edges, or rim arcs in the long class, have $(3d,\pi)$-separated ends and
represent edges of $P$. In the long class it is
typed, with simple digraphs $R^0$ and $R^K$, and
satisfies~\eqref{eq:overview:successor-disjointness}: at each hub $u$, no
type-$0$ spoke joins $u$ to $\pi(v)$ for a type-$K$ spoke $vu$. Informally, with
probability close to one there are absorbers such that the completion succeeds
on every divisible completion host (physically injective in the long class)
that contains the absorbers, agrees exactly with $\mathcal B$ on the second
pair $(I,J)$ of the vortex, and, after the absorbers are removed, differs from
$\mathcal B$ by few edges and spokes at each vertex and hub. Formally,
Proposition~\ref{prop:completion:ordinary-construction} for an ordinary
class, with $r_*$ playing the role of $r$, and
Proposition~\ref{prop:completion:marked-construction} for the long class
state the following. With probability at least $1-\chi-n^{-12}$, where
$\chi>0$ is arbitrary as in Section~\ref{sec:overview:assembly}, there is
an extended subgraph $\mathcal A\subseteq\mathcal B$ with a bounded
number of vertices and $\mathcal A[I\cup J]=\varnothing$ such that every
completion host $\mathcal R$ that is divisible (and, in the long class,
physically injective) and satisfies
\begin{equation}
 \mathcal A\subseteq\mathcal R,\qquad
 \mathcal R[I\cup J]=\mathcal B[I\cup J],\qquad
 \Delta_*\bigl((\mathcal R-\mathcal A)\triangle\mathcal B\bigr)
 \le\zeta_{\rm rem}n
 \label{eq:overview:completion-conditions}
\end{equation}
has an ordinary $r_*$-wheel decomposition, or a marked $c$-wheel
decomposition, respectively. Here $\Delta_*$ is the maximum degree at
vertices and hubs, and $\zeta_{\rm rem}>0$ is small compared with $|I|/n$.\footnote{In
the long class, the symmetric difference is taken between the sets of typed
arcs and spokes, and $\Delta_*$ is the larger of its auxiliary and physical
maximum degrees (Section~\ref{subsec:pr:representations}).} The extended graph $\mathcal A$ is the union of the absorbers
(Section~\ref{sec:overview:absorbers}), and the
edges of $G$ underlying its rims form the set $A$ of
Section~\ref{sec:overview:assembly}.

Exact agreement on $I\cup J$ is needed because the sets of the vortex shrink.
With $\mathcal A$ set aside, the first cover-down step
(Section~\ref{sec:overview:completion}) covers every rim edge and spoke with
an endpoint outside $I\cup J$. Its estimates concern the scales $n$ and
$|I|$, and $\zeta_{\rm rem}n$ is small compared with $|I|$, so it tolerates a
difference of $\zeta_{\rm rem}n$ at each vertex and hub. The later pairs lie
inside $I\cup J$ and eventually become much smaller than $\zeta_{\rm rem}n$,
so a difference of this size could not be tolerated there, and we require
$\mathcal R$ to agree exactly with $\mathcal B$ on $I\cup J$.

The packing and the greedy stage must therefore embed the unreserved parts in
$S$ so
that the unused edges of $S$, with the spokes specified below, form a
completion host $\mathcal R$ as above. The condition $S[I]=S^0[I]$
in~\eqref{eq:overview:preparation-conditions} allows the greedy stage to
make $\mathcal R[I]$ agree with $\mathcal B[I]$, and the
condition $A\subseteq E(S)$ keeps the rim edges of $\mathcal A$ in $S$.

\paragraph{Embedding the rest of the unreserved parts.}
The approximate packing cannot control which edges of $S$ and which
pairs $vu$ it leaves unused, so the greedy stage must use specific edges and
vertices: those that would otherwise make $\mathcal R$
differ from $\mathcal B$ inside $I\cup J$, and the edges that a
completion host may not contain. This is possible because the greedy stage
embeds the comparatively few remaining vertices one at a time. For each $u\in U$,
let $Q_u$ be the graph obtained from $F_u^\circ$ by deleting the edges
already packed and discarding the vertices that become isolated. The graph
$Q_u$ has $\Theta(\nu n)$ vertices, its
components inherit their orientations from $F_u$, and some of its
vertices already have prescribed images. By the choice of the paths in
Section~\ref{sec:overview:most-complement}, no two of these vertices are
adjacent, so every edge of $Q_u$ has an end without a prescribed image. The greedy stage extends the
prescribed maps to edge-disjoint embeddings of all the graphs $Q_u$ in $S$.

As in Keevash and Staden~\cite[Section~9.2]{KeevashStaden2022}, the vertices
and edges of the graphs $Q_u$ without prescribed images are embedded greedily
(Lemma~\ref{lem:new:prescribed-embedding}). Their images, which we call
\emph{free}, are chosen in $\mathcal B$ outside $\mathcal A$:
vertices outside $I$ joined to $u$ by spokes, and edges in their sampled
directions. The edges and vertices that the greedy stage must use each lie
inside $I$ or outside $\mathcal B$, so the greedy embedding never
chooses them as free images, and they have to be prescribed in advance. They
are the unused edges of $S$ inside $I$ that are
not rim edges of $\mathcal B$, the unused edges whose ends are not
$(3d,\pi)$-separated,\footnote{In the long class, this excludes the edges
sampled for type-$K$ completion whose auxiliary arcs have $(3d,\pi)$-separated
ends.} and,
for
$u\in J$, the vertices $v\in I$ such that $vu$ is not a spoke of $\mathcal B$.
We place these few prescriptions so that every other edge of $Q_u$ has an end
whose image the greedy embedding can still choose. For every hub $u$ and all
distinct $x,y$, there are $\Omega(n)$ vertices $z$ allowed as free images at
$u$ such that $x\to z$ and $z\to y$ are allowed images of edges of $Q_u$. Since
every vertex of $Q_u$ has at most two neighbors, such vertices $z$ let the
greedy embedding choose an image even for a vertex of $Q_u$ whose two
neighbors already have images. The greedy embedding uses
$O(\sqrt\nu\,n)$ edges at every vertex and leaves $\mathcal B[I\cup J]$ untouched.

\paragraph{The extended graph left for completion.}
\phantomsection\label{sec:overview:preparation}%
Let $\mathcal R$ consist of the edges of $S$ that no embedded copy of an
unreserved part uses, together with the following spokes. In an ordinary
class, $vu$ is a spoke if the embedding of $F_u^\circ$ does not use $v$. In the
long class, the spokes at $u$ join $u$ to the vertices not used by the
embedding of $F_u^\circ$ and to the starting images $a$ of the reserved paths
of $F_u$. The embedding of $F_u^\circ$ uses these starting images, but each of
them is the marked head of a wheel at $u$ in the completion
(Section~\ref{sec:overview:reserved}). The spokes at $u$ have type $K$ exactly
at the vertices of the completion intervals sampled at $u$
(Section~\ref{sec:overview:most-complement}). The
differences between $\mathcal R$ and
$\mathcal B$ come from replacing $S^0$ by $S$, the greedy stage, the
unassigned edges and spokes, those left over by the packing, the
edges that the separation conditions of Section~\ref{sec:overview:most-complement}
exclude from the packing or from $\mathcal B$ and, in the long class, the type
changes described below. Each of these changes few edges at every vertex
and hub, so $\mathcal R-\mathcal A$ differs from $\mathcal B$ by a graph
of small maximum degree, as required
in~\eqref{eq:overview:completion-conditions}. By construction, and in the
long class after the adjustments described below,
$\mathcal A\subseteq\mathcal R$ and
$\mathcal R[I\cup J]=\mathcal B[I\cup J]$. In an ordinary class,
$\mathcal R$ is $r_*$-wheel-divisible by the argument of
Section~\ref{sec:overview:reserved}, so
Proposition~\ref{prop:completion:ordinary-construction} decomposes it,
and the rims at each hub complete the reserved cycles.

\paragraph{Divisibility in the long class.}
Here the marked divisibility
identities~\eqref{eq:overview:marked-divisibility} involve the
directions and types of the unused arcs, which the regularity of $S$ does
not control, and a reserved path, unlike a reserved cycle, is open. Both
issues are handled by adjusting directions and types, without changing
the edge set of $S$. First, before packing, we orient $S$ so that every
vertex has equal in- and outdegree, by reversing directed paths of length two
formed by unassigned edges outside $S[I]$
(Lemma~\ref{lem:simp:orientation-routing}). So every edge of $S$ that was
assigned to packing or completion, or lies in $S[I]$, keeps its sampled
direction.

Second, after the unreserved parts are embedded, let $D_{\rm un}$ be the
digraph of unused arcs of $S$ and $h_K(v)$ the number of hubs at which $v$
lies in a completion interval. The embedding of $F_u^\circ$ follows the
orientation of the cycles of $F_u$, so it uses one incoming and one outgoing
arc at every vertex it occupies, except for only an incoming arc at the
starting image $a$ of a reserved path and only an outgoing arc at its
terminal image $\pi^d(a)$. As every vertex has equal in- and outdegree in
$S$ and each completion interval
$I_a$ contains $a,\ldots,\pi^{d-1}(a)$, the imbalance of $D_{\rm un}$
telescopes along $\pi$:
\begin{equation}
 d^+_{D_{\rm un}}(v)-d^-_{D_{\rm un}}(v)=h_K(v)-h_K\bigl(\pi^{-1}(v)\bigr)
 \qquad(v\in V).
 \label{eq:overview:telescoping}
\end{equation}
Keevash and Staden discard some of their sampled intervals so that both sides
of the corresponding identity vanish~\cite[Section~4]{KeevashStaden2022}. We
keep the sampled intervals and repair this imbalance with type-$K$ arcs:
by the definition~\eqref{eq:overview:physical-image} of physical edges,
giving type $K$ to an arc
$x\to\pi(v)$ of $D_{\rm un}$ moves its auxiliary head from $\pi(v)$ to $v$
and keeps its tail and physical edge. If exactly $h_K(v)$ of the arcs of
$D_{\rm un}$ entering $\pi(v)$ receive type $K$, for every $v$, then
by~\eqref{eq:overview:telescoping} the auxiliary in- and outdegrees of every
vertex $v$ agree, and $v$ has exactly $h_K(v)=d_{H^K}(v)$ incoming type-$K$
arcs. Initially, an unused arc $x\to y$ has type $K$ if its physical edge was
sampled for type-$K$ completion and
$\operatorname{dist}_\pi(x,\pi^{-1}(y))>3d$, and type $0$ otherwise. A greedy
choice (Lemma~\ref{lem:new:marked-indegree-correction}) then attains these
indegrees by changing the types of some unused arcs, few of them at any one
vertex, without moving any edge or reversing any arc. These type changes
leave $\mathcal R[I\cup J]$ and the arcs of $\mathcal A$ unchanged, and every
arc still has $(3d,\pi)$-separated ends. The remaining
identities of~\eqref{eq:overview:marked-divisibility}
and~\eqref{eq:overview:successor-disjointness} hold by construction, and
$\mathcal R$ is physically injective because it represents each unused edge
of $S$ once. Proposition~\ref{prop:completion:marked-construction} therefore
decomposes $\mathcal R$, and Lemma~\ref{lem:reconstruction:paths} turns the
wheels at each hub into the reserved paths with their prescribed endpoints.

\subsection{Cover-down steps along the vortex}
\label{sec:overview:completion}

The completion stage is the part of our proof that differs most from
that of Keevash and Staden, who carry it out with their decomposition
theorems~\cite[Theorems~3.1 and~3.3]{KeevashStaden2022}. We describe the
ordinary case and the load corrections for marked wheels, and
Section~\ref{sec:overview:absorbers} lists the other changes for marked
wheels.

An approximate packing alone leaves some edges and spokes uncovered, so, as
described in Section~\ref{sec:intro:proof-ideas}, the completion proceeds by
cover-down steps along the vortex. Each~\emph{cover-down step} starts from a
remainder on one pair of the vortex and covers every rim edge and spoke with an
endpoint outside the~\emph{next pair}, using only few edges inside that pair at
each vertex and hub. Iterating the cover-down step
confines the remainder to the last pair, of bounded size (the
\emph{cover-down lemma}, Lemmas~\ref{lem:completion:ordinary-vortex}
and~\ref{lem:completion:marked-vortex}), and the absorbers set aside in
advance, one for each possible remainder on this pair, complete the
decomposition (Lemmas~\ref{lem:completion:ordinary-absorbers}
and~\ref{lem:completion:marked-absorbers}).
Iterative absorption originates
in~\cite{KnoxKuhnOsthus2015,KuhnOsthus2013Hamilton}, and randomized
variants have given threshold results for designs and perfect
matchings~\cite{SahSawhneySimkin2023,KangEtAl2023Latin,KangEtAl2024Matchings,PhamEtAl2022Toolkit}.
Related work includes the existence theorems for designs of
Keevash~\cite{KeevashDesigns2014,KeevashDesignsII2018} and the refined
absorption method of Delcourt and Postle~\cite{DelcourtPostleRefined2024} (see
the survey of Postle~\cite{Postle2026Survey}).

\paragraph{The vortex.}
The vortex (Definition~\ref{gls:vortex}) consists of nested pairs
\begin{equation*}
 (V,U)=(V_0,U_0)\supseteq(V_1,U_1)\supseteq\cdots\supseteq(V_\ell,U_\ell),
 \qquad (V_1,U_1)=(I,J),
\end{equation*}
where $|V_{i+1}|=\lfloor\epsilon|V_i|\rfloor$ and
$|U_{i+1}|=\lfloor\epsilon|U_i|\rfloor$, and the sizes of $V_\ell$ and $U_\ell$
are bounded independently of $n$. We also
set $(V_{\ell+1},U_{\ell+1}):=(\varnothing,\varnothing)$. The sets are chosen
so that, for $j\in\{i+1,i+2\}$ with $j\le\ell$, each vertex of $V_i$ has
about $D_0|V_j|/n$ neighbors of $P$ in $V_j$, where $P$ is $D_0$-regular. So
each graph $P[V_i]$ is nearly regular of degree about $D_0|V_i|/n$, like $P$
itself, and the same arguments apply to every pair $(V_i,U_i)$, which we
call \emph{level}~$i$ of the vortex. The vortex and $\pi$
are fixed before sampling, with $\pi(V_i)=V_i$ for every $i$, so the
successor encoding restricts to every level and the restriction of
$\mathcal B$ to $V_i\cup U_i$ is a random completion subgraph of the same kind.
For $0\le i<\ell$, step~$i$, a cover-down step, starts from a remainder on $(V_i,U_i)$ and
leaves one on the next pair $(V_{i+1},U_{i+1})$.

\paragraph{The cover-down step.}
Fix $i$. The cover-down step on $(V_i,U_i)$
(Lemmas~\ref{lem:completion:ordinary-cover-down}
and~\ref{lem:completion:marked-cover-down}) has four parts.
\begin{enumerate}[label=(\arabic*)]
\item Inside the next pair, we choose a sparse set $Y$ of rim edges and
spokes of the current remainder, each with exactly one end in
$V_{i+2}\cup U_{i+2}$, such that the current remainder induced on the next
pair, without the edges of $Y$, satisfies the divisibility
conditions~\eqref{eq:overview:ordinary-divisibility} for $r=r_*$ at every
vertex and hub of $(V_{i+2},U_{i+2})$. As the current remainder is divisible
as well, the edges of $Y$ together with the rim edges and spokes joining
$V_{i+2}\cup U_{i+2}$ to the outside of the next pair then satisfy these
conditions at the same vertices and hubs, and part~(2) covers them (see also
the second bound in~\eqref{eq:overview:no-accumulation} below).
\item Each edge of $Y$ is extended to a
wheel whose other vertices lie outside the next pair. The remaining edges
joining $V_{i+2}\cup U_{i+2}$ to vertices and hubs outside the next pair are
then covered by wheels with one vertex in $V_{i+2}\cup U_{i+2}$ and all
others outside the next pair.
\item Wheels with corrected weights are packed approximately on
$(V_i\setminus V_{i+2},U_i\setminus U_{i+2})$, using no edge inside the
next pair.
\item The remaining edges with an endpoint outside the next pair are
covered by wheels that use few edges inside it.
\end{enumerate}
Once parts~(3) and~(4) have covered the remaining edges with an endpoint
outside the next pair, the remainder lies on $(V_{i+1},U_{i+1})$. It is
$r_*$-wheel-divisible and, since no part uses an edge inside
$V_{i+2}\cup U_{i+2}$, it
still agrees there with the remainder at the start of step~$i$.

\paragraph{Correcting the loads before the packing of part~(3).} The packing in part~(3)
is applied to what part~(2) leaves of the current remainder, without its edges
inside the next pair and without the reservoir edges set aside for part~(4)
(see below). In this graph, it must leave few uncovered edges and spokes at
each vertex and hub compared with the size of the next pair. We fix the initial
wheel weights for each cover-down step before sampling, so that, as for the
candidate wheels (Section~\ref{sec:overview:most-complement}), their loads on
$\mathcal B$ can be estimated by concentration. We also fix how far these
initial loads may deviate from one before choosing how few uncovered edges and
spokes we need at each vertex and hub. The approximate decomposition theorem
of Condon, Kim, K\"uhn and Osthus~\cite[Theorem~1.2]{CKKO2019} does not allow
this order. It fixes first the proportion of edges left uncovered, and only
then, depending on this proportion, the error allowed in the degrees of the
graph to be approximately decomposed. As described in
Section~\ref{sec:intro:proof-ideas}, we therefore correct the weights so that
every load is exactly one (Sections~\ref{sec:four:relative-weights}
and~\ref{sec:four:marked-wheel-weights}), which requires $d_R(v)=2d_H(v)$ at
every rim vertex. This identity holds only approximately in the graph that
part~(3) packs.

We first
delete a sparse subgraph, whose edges are covered in part~(4), so that the
remaining graph satisfies $d_R(v)=2d_H(v)$ at every rim vertex. For a rim edge $e=xy$ of the remaining graph, a unit correction is
obtained from the difference between fractional $C_{r_*}$-decompositions of
$P[X]$ and of $P[X]-e$, which has load one on $e$ and load zero on every
other edge of $P[X]$. Here $X\ni x,y$ is a $(3d,\pi)$-separated set of large
constant size such that $P[X]$ has minimum degree above $\delta_{C_{r_*}}|X|$ by
a fixed fraction of $|X|$, so that, as $\delta^*_{C_{r_*}}\le\delta_{C_{r_*}}$
(Section~\ref{sec:overview:most-complement}), both $P[X]$ and $P[X]-e$ have
fractional $C_{r_*}$-decompositions. The difference is lifted to a hub $u$ and averaged
over all pairs $(u,X)$ for which the remaining graph contains all edges of
$P[X]$ and all spokes from $X$ to $u$. Adding these unit
corrections, each multiplied by one minus the rim load at its edge, makes
every rim load one. The spoke loads are corrected afterwards
(Theorem~\ref{thm:pr:ordinary-wheel-weights}): since every rim load is now one
and $d_R(v)=2d_H(v)$, the deviations of the spoke loads from one add up to
zero at every rim vertex $v$, and wheels at two hubs $u,u'$ can transfer spoke
load from $vu'$ to $vu$ without changing any rim load.
Since the unit corrections and the transfers of spoke load are each spread over
many wheels, and the initial loads are close to one, the corrected weights
remain positive and of the same order, so the counting
argument of Section~\ref{sec:overview:most-complement} bounds their
codegrees in terms of the size of the current pair.

For marked wheels, the rim loads form a circulation, so, as explained in
Section~\ref{sec:intro:proof-ideas}, they cannot be corrected one at a time as
for ordinary wheels. After the analogous
deletion of a sparse subgraph, every vertex has equal in- and outdegree in the
graph that is packed, as~\eqref{eq:overview:marked-divisibility} requires, so
the deviations of the rim loads from one also form a circulation. We write them
as a scaled difference of the rim loads of two weightings of directed cycles
with exactly prescribed arc loads (Theorem~\ref{thm:capacity:marked-numerical}),
which we construct from the path weightings of
Section~\ref{sec:overview:most-complement}, and distribute these cycle weights
over the hubs. Once every rim load equals one,
the marked divisibility identities~\eqref{eq:overview:marked-divisibility}
make the deviations
of the spoke loads of each type from one add up to zero at every vertex of
$V$. Moving suitable weight between wheels with the same rim at different hubs
changes no rim load, keeps these deviations adding up to zero at every vertex
of $V$, and makes them add up to zero also at every hub.
Lemma~\ref{lem:four:sparse-alternating} then writes the deviations, with
bounded coefficients, as a combination of changes by $1,-1,1,-1$ of the loads
of four spokes $vu,v'u,v'u',vu'$ of one type, where $v,v'\in V$ and
$u,u'\in U$. Each such change is realized by two rims of marked wheels that
differ only in one vertex, $v$ in one rim and $v'$ in the other. The wheel at
$u$ whose rim contains $v$ and the wheel at $u'$ whose rim contains $v'$ get
weight~$1$, the other two wheels with these rims at $u$ and $u'$ get
weight~$-1$, and all other loads cancel.

\paragraph{Covering the boundary.}
We call the rim edges and spokes that join the next pair to the vertices and
hubs outside it~\emph{boundary edges}. Before the packing of part~(3), as in
the third author's thesis~\cite[Lemma~2.7.1]{Oviedo2024Thesis}, we set aside
random reservoirs of boundary edges. In part~(4), the rim edges and spokes with
both ends outside the next pair that are still uncovered after this packing are
covered first, by wheels whose other vertices lie inside the next pair and whose
edges to it come from these reservoirs. Every edge that part~(4) still has to
cover is then a boundary edge, and each hub and rim vertex outside the next pair is treated
locally (Figure~\ref{fig:overview:local-cover-down}).
By the choice of the reservoirs, the remaining neighbor sets of these
vertices and hubs are small, any two of them share few vertices, and every
vertex lies in few of them. Edges inside the next pair complete the wheels as
follows.
\begin{itemize}
\item At a hub $u\in U_i\setminus U_{i+1}$, the remaining spoke neighbors
lie in $V_{i+1}\setminus V_{i+2}$, and an $r_*$-cycle factor on them gives
wheels covering every remaining spoke at $u$.
\item At a rim vertex $v\in V_i\setminus V_{i+1}$, the identity
$d_R(v)=2d_H(v)$ gives two remaining rim edges for each remaining spoke. For
$r_*\ge4$, we pair each remaining spoke $vw$ with two remaining rim neighbors
$x,y$ of $v$ joined to $w$ by spokes, and a path from $x$ to $y$ in the spoke
neighborhood of $w$ inside $V_{i+1}\setminus V_{i+2}$ completes the wheel.
For $r_*=3$, a triangle factor on the rim neighbors and the hubs adjacent to
$v$ gives these wheels at once: each triangle
consists of a hub $w$ and two rim neighbors $x,y$ of $v$, and $vxy$ is the rim
of a wheel at $w$.
\end{itemize}
These cycle and triangle factors lie in $\mathcal B$, whose small
density makes its minimum degree too small for the theorem of K\"uhn and
Osthus~\cite{KuhnOsthus2009Packings} on perfect packings. By contrast, in the
iterative absorption for triangles of Barber, Glock, K\"uhn, Lo, Montgomery and
Osthus~\cite{BarberEtAl2020Minimalist}, the remaining edges $vy_1,\ldots,vy_k$
at a vertex $v$ outside the next set of their vortex are covered by
triangles $vy_jy_{j'}$
whose third edges $y_jy_{j'}$ form a perfect matching on $\{y_1,\ldots,y_k\}$,
and a minimum degree condition suffices to find such a matching. Moreover, the vertex sets of our factors depend on
earlier choices, which depend on $\mathcal B$, so we cannot fix them
before sampling and apply a result on random graphs. Instead, we use
absorption to prove Lemma~\ref{lem:simp:profile-factor}. In its simplest form,
it concerns a family $\mathcal C$ of cycles of a fixed length $q$ on a large
vertex set $W$ whose size is divisible by $q$. Suppose that the cycles in
$\mathcal C$ can be given weights of order $|W|^{1-q}$ whose sum at every vertex
is close to one. Suppose also that, for
every set $X$ of $q$ vertices of $W$, there are $\Omega(|W|^{q^2})$ sets
$Z\subseteq W\setminus X$ of $q^2$ vertices such that $\mathcal C$ has a cycle
factor on $Z$, that is, vertex-disjoint cycles in $\mathcal C$ whose vertex
sets partition $Z$, and a cycle factor on $Z\cup X$ whose cycles each meet $X$
at most once. Then $\mathcal C$ has a cycle factor on $W$. In general,
Lemma~\ref{lem:simp:profile-factor} also allows classes of vertices that every
cycle meets in prescribed numbers, with class sizes proportional to these
numbers. Conditions of this kind hold in
$\mathcal B$ with high probability. From
Lemma~\ref{lem:simp:profile-factor},
Lemma~\ref{lem:new:bernoulli-factor} obtains the factors used here, and
Theorem~\ref{thm:simp:profile-finite-cleanup} obtains those used to build the
absorbers for the completion stage (Section~\ref{sec:overview:absorbers}).

The cycle factors at hubs, the triangle factors and, for $r_*\ge4$, the spokes
to the paired rim neighbors use edges inside the next pair. We select them
together, with pairwise disjoint edge sets and a union of small maximum
degree, by a selection lemma (Lemma~\ref{lem:new:bounded-degree-selection})
inspired by~\cite[Lemma~10.7]{BKLO2016}
and~\cite[Lemma~3.10]{BarberEtAl2020Minimalist}. This selection uses that, as
noted above, any two of the remaining neighbor sets of the vertices and hubs
outside the next pair share few vertices, and that every vertex lies in few of
them. Then, for $r_*\ge4$, we complete the paths between the paired rim
neighbors greedily.

\begin{figure}[htbp]
\centering
\begin{tikzpicture}[x=1cm,y=1cm,font=\small,
 vertex/.style={circle,fill=black,inner sep=1.7pt},
 outer/.style={rounded corners=5pt,draw=gray!65},
 inner/.style={rounded corners=4pt,draw=blue!45!black,fill=blue!3},
 boundary/.style={black,line width=1.15pt},
 added/.style={blue!65!black,line width=.7pt}]
\begin{scope}
 \node[anchor=west,font=\small\bfseries] at (-.1,2.85) {(a) A hub outside $U_{i+1}$};
 \draw[outer] (0,-1.55) rectangle (3.25,2.15);
 \draw[outer] (4.0,-1.55) rectangle (6.15,2.15);
 \node at (1.62,2.4) {$V_i$};
 \node at (5.08,2.4) {$U_i$};
 \draw[inner] (.2,-1.35) rectangle (3.05,1.9);
 \node at (1.62,1.63) {$V_{i+1}$};
 \draw[inner] (4.2,.7) rectangle (5.95,1.9);
 \node at (5.08,1.3) {$U_{i+1}$};
 \coordinate (hub) at (5.08,-.1);
 \coordinate (a1) at (.65,1.1);
 \coordinate (a2) at (2.6,1.1);
 \coordinate (a3) at (2.6,.35);
 \coordinate (a4) at (.65,.35);
 \coordinate (b1) at (.65,-.4);
 \coordinate (b2) at (2.6,-.4);
 \coordinate (b3) at (2.6,-1.15);
 \coordinate (b4) at (.65,-1.15);
 \foreach \z in {a1,a2,a3,a4,b1,b2,b3,b4}
   {\draw[boundary] (\z)--(hub);}
 \draw[added] (a1)--(a2)--(a3)--(a4)--cycle;
 \draw[added] (b1)--(b2)--(b3)--(b4)--cycle;
 \foreach \z in {a1,a2,a3,a4,b1,b2,b3,b4}
   {\node[vertex] at (\z) {};}
 \node[vertex,label=right:$u$] at (hub) {};
 \node[anchor=north,align=center,text width=6.2cm] at (3.05,-1.72)
   {A $C_4$-factor on the spoke neighbors\\gives two $4$-wheels with hub $u$.};
\end{scope}
\begin{scope}[xshift=7.25cm]
 \node[anchor=west,font=\small\bfseries] at (-.1,2.85) {(b) A vertex outside $V_{i+1}$};
 \draw[outer] (0,-1.55) rectangle (3.8,2.15);
 \draw[outer] (4.35,-1.55) rectangle (6.5,2.15);
 \node at (1.9,2.4) {$V_i$};
 \node at (5.43,2.4) {$U_i$};
 \draw[inner] (1.4,-1.35) rectangle (3.6,1.9);
 \node at (2.5,1.63) {$V_{i+1}$};
 \draw[inner] (4.55,-1.35) rectangle (6.3,1.9);
 \node at (5.43,1.63) {$U_{i+1}$};
 \coordinate (v) at (.45,0);
 \coordinate (x) at (1.9,.9);
 \coordinate (z) at (3.1,0);
 \coordinate (y) at (1.9,-.9);
 \coordinate (w) at (5.43,-.45);
 \draw[added] (x)--(w) (z)--(w) (y)--(w);
 \draw[boundary] (v)--(w);
 \draw[boundary] (v)--(x) (v)--(y);
 \draw[added] (x)--(z)--(y);
 \node[vertex,label=left:$v$] at (v) {};
 \node[vertex,label=above:$x$] at (x) {};
 \node[vertex,label=above:$z$] at (z) {};
 \node[vertex,label=below:$y$] at (y) {};
 \node[vertex,label=right:$w$] at (w) {};
 \node[anchor=north,align=center,text width=6.6cm] at (3.25,-1.72)
   {The path $xzy$ completes $vx,vy$ to a $4$-cycle.\\The four spokes to $w$ complete the wheel.};
\end{scope}
\draw[boundary] (1.2,-2.85)--(2,-2.85);
\node[anchor=west] at (2.15,-2.85) {boundary edges to cover};
\draw[added] (7.25,-2.85)--(8.05,-2.85);
\node[anchor=west] at (8.2,-2.85) {inner edges completing the wheels};
\end{tikzpicture}
\caption{The two local boundary constructions, for ordinary $4$-wheels:
(a) at $u\in U_i\setminus U_{i+1}$, and (b) at $v\in V_i\setminus V_{i+1}$,
with $w\in U_{i+1}$.}
\label{fig:overview:local-cover-down}
\end{figure}
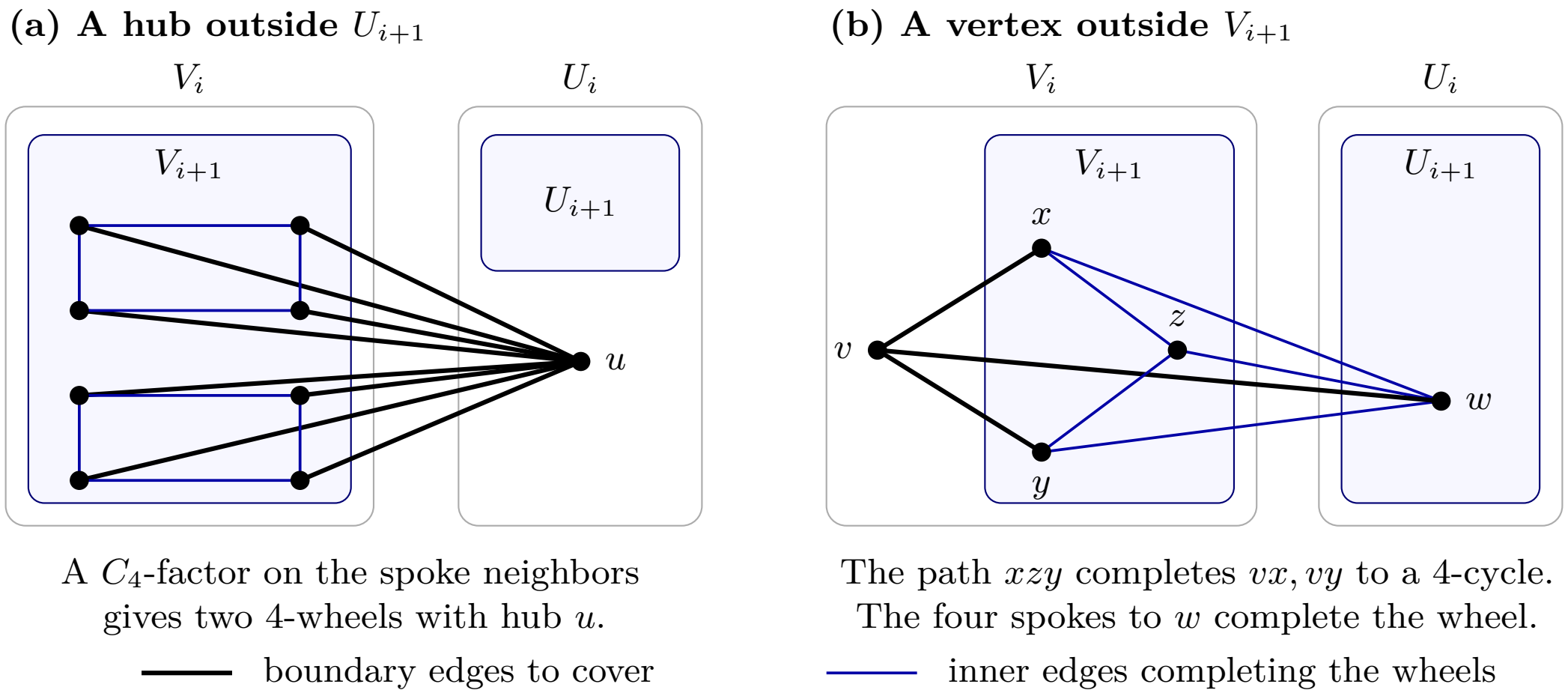

\paragraph{Estimates for the random completion subgraph.} Since $P$ need not be typical, we prove directly for
$\mathcal B$ the estimates that the completion uses, on each level~$i$
at which a cover-down step is applied
(Lemmas~\ref{lem:completion:ordinary-near:balance}--\ref{lem:completion:ordinary-near:packing}, and
Lemmas~\ref{lem:completion:marked-near:balance}--\ref{lem:completion:marked-near:packing} for marked wheels). For ordinary wheels they
include degrees, the \emph{restricted balance} $d_R(v;V_j)-2d_H(v;U_j)$ for
$j=i+1,i+2$ (here $d(v;X)$ counts the neighbors of $v$ in $X$), common
neighborhoods and weighted cycle counts through prescribed vertices and edges.
They also include the loads of the initial wheel weights of the cover-down
steps, which are fixed before sampling, and the numbers of the structures that
correct these loads, such as the pairs $(u,X)$ of the unit corrections. 
All these estimates hold simultaneously for
all prescribed vertices and edges in a list fixed before sampling. Some of
these counts are estimated around a common value. For example,
within one level, $(3d,\pi)$-separated pairs of rim vertices have about the
same number
of common hubs, that is, hubs joined to both by spokes, and pairs of
distinct hubs have about the same number of common spoke neighbors. These
estimates are much weaker than typicality, which sampling
alone does not guarantee under our degree hypothesis: even for pairs of rim
vertices, the expected sizes of the common rim neighborhoods in $\mathcal B$
need not be close to a common value.
To carry the estimates from one cover-down step to the next, we
bound the use of edges inside the next pair and, more strongly, of those among
them meeting the pair one level deeper.

\paragraph{Why the errors do not accumulate.}
A cover-down step uses no edge inside the pair one level deeper
than the next one, so at the start of each cover-down step the remainder agrees exactly
with $\mathcal B$ inside the next pair. In detail,
let $\mathcal R_i$ be the remainder on the pair $(V_i,U_i)$, and set
$\mathcal B_i:=\mathcal B[V_i\cup U_i]$. Here $\mathcal R$ is the completion
host of Section~\ref{sec:overview:rest-complement} and
$\mathcal R_0:=\mathcal R-\mathcal A$, which is divisible because
$\mathcal A$ itself has a decomposition, as it absorbs the empty
remainder (Section~\ref{sec:overview:absorbers}). The equality
$\mathcal R_i[V_{i+1}\cup U_{i+1}]=\mathcal B_{i+1}$ holds for $i=0$
because, as required in Section~\ref{sec:overview:rest-complement},
$\mathcal R[I\cup J]=\mathcal B[I\cup J]$ and
$\mathcal A[I\cup J]=\varnothing$, and it persists because step $i$ uses
no edge inside $V_{i+2}\cup U_{i+2}$. If $E_{i+1}$ denotes the set of
edges inside the next pair used in step $i$, then
\begin{equation}
 \mathcal R_{i+1}=\mathcal B_{i+1}-E_{i+1},\qquad
 \Delta_*(E_{i+1})\le\gamma n_{i+1},\qquad
 \Delta_*(E'_{i+1})\le\sigma n_{i+1},
 \label{eq:overview:no-accumulation}
\end{equation}
where $n_{i+1}:=|V_{i+1}|$, $\Delta_*$ is the maximum degree at vertices
and hubs as in~\eqref{eq:overview:completion-conditions}, $E'_{i+1}$ consists
of the edges of $E_{i+1}$ meeting $V_{i+2}\cup U_{i+2}$, $\gamma$ is small
compared with the ratio $\epsilon$ between the sizes of consecutive vertex
sets of the vortex, and $\sigma$ is much smaller still. Thus, for $0\le i<\ell$,
the remainder $\mathcal R_{i+1}$ left by step~$i$ differs from $\mathcal B$ on
level~$i+1$ only by the edges $E_{i+1}$ that step~$i$ uses there, so the errors
of different cover-down steps do not add up.

The first bound in~\eqref{eq:overview:no-accumulation} comes from the load
corrections. As every load of the corrected weights equals one, the packing of
part~(3) can leave far fewer uncovered edges than the reservoirs contain (see
the paragraph on correcting the loads), so the reservoirs can be sparse and part~(4) uses few edges inside the
next pair. The second bound holds because the only edges meeting
$V_{i+2}\cup U_{i+2}$ that step~$i$ uses inside the next pair are those of
$Y$: the wheels of part~(2) use no other edge inside the next pair, and
parts~(3) and~(4) use no edge meeting $V_{i+2}\cup U_{i+2}$. The edges of $Y$
are few because, at every vertex of $V_{i+2}$, the restricted balance of the
current remainder with respect to $V_{i+1}$, which $Y$ corrects, is inherited
from $\mathcal B$ and hence small. For ordinary wheels, the second bound is needed because step~$i+1$
uses restricted balances with respect to $V_{i+2}$ and $V_{i+3}$ that must be
small compared with $\gamma n_{i+2}$, and these differ from their values in
$\mathcal B$ only through the edges of $E'_{i+1}$. The two bounds keep the estimates that step~$i+1$ needs accurate, and in
the first cover-down step the estimates also tolerate the difference between
$\mathcal R-\mathcal A$ and $\mathcal B$
(Section~\ref{sec:overview:rest-complement}). After the last cover-down step, the
remainder lies on the last pair $(V_\ell,U_\ell)$, is a subgraph of
$\mathcal B_\ell$ by~\eqref{eq:overview:no-accumulation}, and is divisible
because every cover-down step removes whole wheels from a divisible remainder. So
the absorbers need to handle only the divisible subgraphs of $\mathcal B_\ell$.

\subsection{Absorbers for the final remainder}
\label{sec:overview:absorbers}

Recall that the union $\mathcal A$ of the absorbers
(Section~\ref{sec:overview:rest-complement}) is chosen right after sampling. At
that time, the embeddings of the unreserved parts and
the cover-down steps are unknown, so $\mathcal A$ must absorb every
divisible subgraph of $\mathcal B[V_\ell\cup U_\ell]$. These subgraphs
form a set $\mathcal L$ of bounded size.
For an extended graph $L$, an
\phantomsection\label{gls:ordinary-wheel-absorbers}\emph{$r_*$-wheel
absorber for $L$} is an extended graph $A_L$ edge-disjoint from $L$ such
that $A_L[V(L)]=\varnothing$ and both $A_L$ and $A_L\cup L$ admit
$r_*$-wheel decompositions. Right after sampling
(Section~\ref{sec:overview:assembly}), we choose pairwise
edge-disjoint absorbers $A_L\subseteq\mathcal B$ for all
$L\in\mathcal L$, one after another.\footnote{These are exclusive absorbers
in the terminology of~\cite{BarberEtAl2020Minimalist}: each absorbs only its
own remainder.}
The vertices of each $A_L$ outside $V(L)$
lie outside $I\cup J$, so that $\mathcal A$ has no
edge inside $I\cup J$ (Section~\ref{sec:overview:rest-complement}),
and at each choice the earlier absorbers exclude only boundedly many
vertices. The graph $\mathcal A$ stays unused until
the cover-down steps leave a remainder $L$. Then a decomposition of
$A_L\cup L$, together with decompositions of the other absorbers,
decomposes $\mathcal A\cup L$. In the long class, $\mathcal L$ consists of
the marked
$c$-wheel-divisible typed extended subgraphs of
$\mathcal B[V_\ell\cup U_\ell]$, and each new absorber also avoids the
physical edges of the earlier ones
(Theorem~\ref{thm:new:marked-relative-absorber}).

To construct the absorbers we use transformers. For vertex-disjoint extended
graphs $\mathcal G$ and $\mathcal G'$ with rim vertices in $V$ and hubs in $U$,
an \phantomsection\label{gls:ordinary-wheel-transformers}\emph{$r_*$-wheel
transformer} between $\mathcal G$ and $\mathcal G'$ is an extended graph $T$,
edge-disjoint from both, such that $T\cup\mathcal G$ and $T\cup\mathcal G'$
admit $r_*$-wheel decompositions. Each absorber $A_L$ is built from a short chain
of transformers that leads from $L$ to an edge-disjoint union of
$r_*$-wheels: the transformers and the graphs after $L$ in the chain form
$A_L$. Indeed, let
$\mathcal G_1,\ldots,\mathcal G_m$ be extended graphs such that
$\mathcal G_m$ is an edge-disjoint union of $r_*$-wheels, and for $i<m$ let
$T_i$ be an $r_*$-wheel transformer between $\mathcal G_i$ and
$\mathcal G_{i+1}$, where all these graphs are pairwise edge-disjoint. By the
definition of transformers and the decomposition of $\mathcal G_m$, both
\begin{equation*}
 A:=\bigcup_{i<m}(T_i\cup\mathcal G_{i+1})
 \qquad\text{and}\qquad
 A\cup\mathcal G_1=\bigcup_{i<m}(\mathcal G_i\cup T_i)\cup\mathcal G_m
\end{equation*}
admit $r_*$-wheel decompositions. So if $A$ has no edge inside
$V(\mathcal G_1)$, then $A$ is an absorber for $\mathcal G_1$. The
transformer method was introduced by Barber, K\"uhn, Lo and
Osthus~\cite[Section~8]{BKLO2016} and developed further
in~\cite{BKLOT2017,GlockThreshold2019,BarberEtAl2020Minimalist,GlockEtAl2023Designs}.

\paragraph{Building the transformers.}
For ordinary wheels we follow the construction in the third author's
thesis~\cite[Section~2.8]{Oviedo2024Thesis}
(Section~\ref{sec:new:ordinary-relative-absorber}). As
in~\cite[Section~8]{BKLO2016} and~\cite[Section~6]{BKLOT2017},
Theorem~\ref{thm:new:ordinary-relative-absorber} builds in $\mathcal B$, for
each $L\in\mathcal L$, a short chain as above from $L$ to a union of
edge-disjoint $r_*$-wheels on new vertices. In fact, its first graph consists
of $L$ and, for each rim edge and each spoke of $L$, a wheel whose only vertex
in $L$ is a rim vertex of this edge or spoke, and these wheels are added to the
absorber.
Theorem~\ref{thm:simp:profile-finite-cleanup} provides the cycle factors that
the transformers use in the common spoke neighborhoods of pairs of hubs
(Section~\ref{sec:overview:completion}). Two such factors let the transformers
move the spokes at a set of vertices from one hub of the pair to the other
while covering the same rim edges (see, for ordinary wheels,
Claim~\ref{clm:ordinary:two-factors} in the proof of
Theorem~\ref{thm:new:ordinary-relative-absorber}).
Section~\ref{sec:four:marked-absorber} builds the absorbers for marked wheels
in the same way, keeping directions and types
(Theorem~\ref{thm:new:marked-relative-absorber}).

\paragraph{What changes for marked wheels.}
The completion in the long class follows the same scheme, with two main kinds of
changes.
\begin{itemize}
\item \emph{Arcs and their physical edges.} In every packing and every
wheel decomposition, distinct wheels must use disjoint sets of auxiliary
arcs and spokes, and their rim arcs must represent disjoint sets of edges of
$G$. Since $\pi(V_i)=V_i$, an arc has both
auxiliary ends in $V_i$ exactly when its physical edge has both ends in
$V_i$, so restricting to a level of the vortex gives the same result for arcs
and for their physical edges.
\item \emph{Typed divisibility.} The marked divisibility
identities~\eqref{eq:overview:marked-divisibility} must be kept, so the
cycle factors that cover the spokes at a hub outside the next pair
(Section~\ref{sec:new:hub-factors}) and those in the transformers have
type-$K$ and type-$0$ parts of sizes in the ratio $1:(c-1)$.
\end{itemize}

\subsection{The degree hypothesis and the organization of the proof}

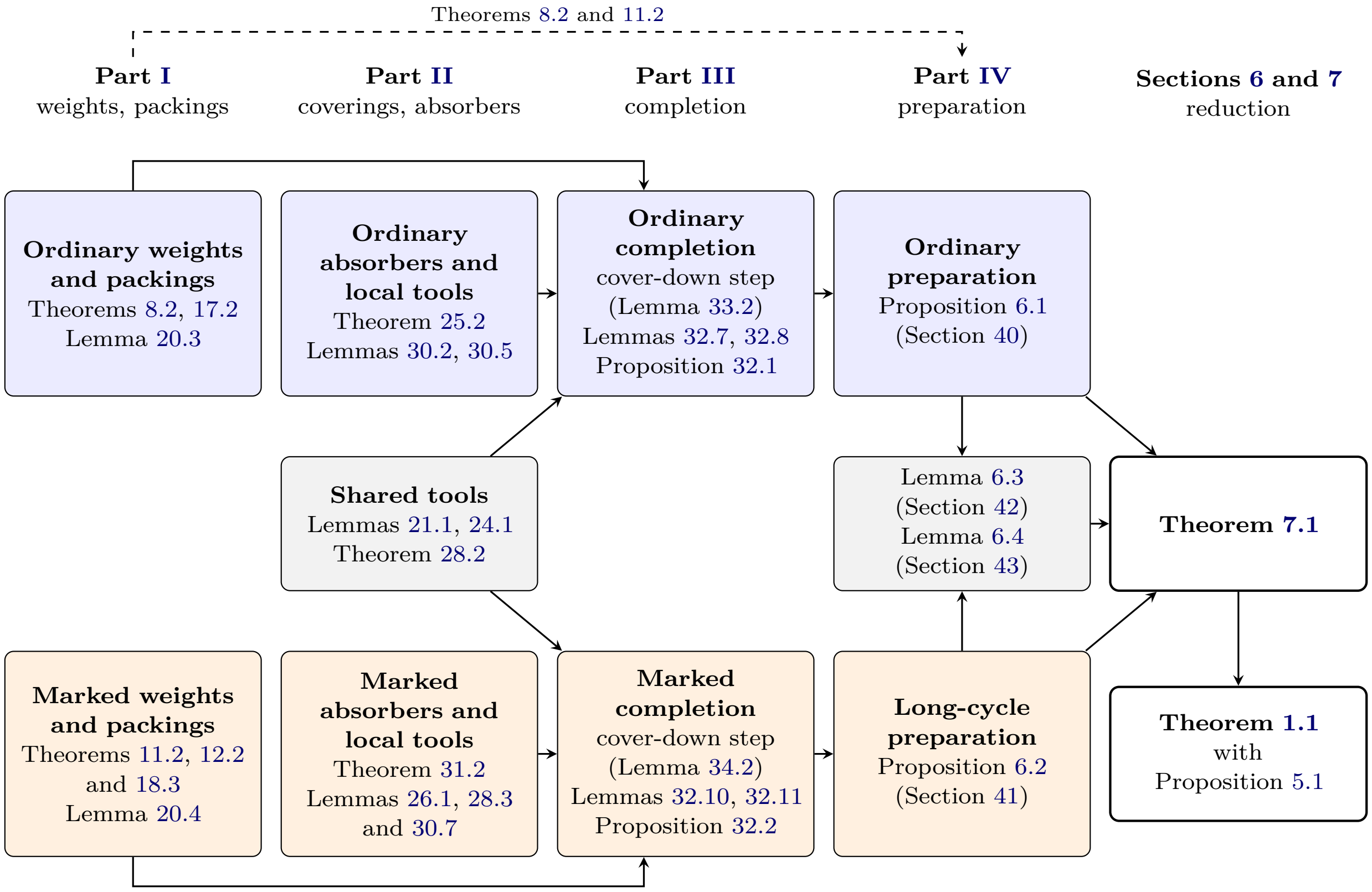
\begin{figure}[tp]
\centering
\begin{tikzpicture}[x=1cm,y=1cm,>=stealth,
 box/.style={draw,rounded corners=3pt,align=center,font=\footnotesize,
 inner sep=3pt,text width=2.85cm},
 tall/.style={box,minimum height=2.45cm},
 mid/.style={box,minimum height=1.6cm},
 head/.style={align=center,font=\footnotesize,text width=3cm},
 arrow/.style={->,semithick}]
\node[head] (hI) at (0,2.4) {\textbf{Part~\ref{part:common-tools}}\\weights, packings};
\node[head] (hII) at (3.3,2.4) {\textbf{Part~\ref{part:covering-absorbers}}\\coverings, absorbers};
\node[head] (hIII) at (6.6,2.4) {\textbf{Part~\ref{part:completion}}\\completion};
\node[head] (hIV) at (9.9,2.4) {\textbf{Part~\ref{part:main-proof}}\\preparation};
\node[head] (hV) at (13.2,2.4) {\textbf{Sections~\ref{sec:main:reduction} and~\ref{sec:family:conclusion}}\\reduction};
\node[tall,fill=blue!8] (Io) at (0,0)
 {\textbf{Ordinary weights}\\\textbf{and packings}\\Theorems~\ref{thm:four:dense-spread}, \ref{thm:pr:ordinary-wheel-weights}\\Lemma~\ref{lem:new:relative-ordinary-packing}};
\node[tall,fill=orange!12] (Im) at (0,-5.5)
 {\textbf{Marked weights}\\\textbf{and packings}\\Theorems~\ref{thm:four:successor-kernel}, \ref{thm:capacity:marked-numerical}\\and~\ref{thm:weights:marked-numerical}\\Lemma~\ref{lem:new:relative-marked-packing}};
\node[tall,fill=blue!8] (IIo) at (3.3,0)
 {\textbf{Ordinary}\\\textbf{absorbers and}\\\textbf{local tools}\\Theorem~\ref{thm:new:ordinary-relative-absorber}\\Lemmas~\ref{lem:completion:ordinary-local-factor}, \ref{lem:completion:triangle-endpoint-factor}};
\node[mid,fill=gray!10] (IIs) at (3.3,-2.75)
 {\textbf{Shared tools}\\Lemmas~\ref{lem:new:bounded-degree-selection}, \ref{lem:new:bernoulli-factor}\\Theorem~\ref{thm:new:fresh-candidacy}};
\node[tall,fill=orange!12] (IIm) at (3.3,-5.5)
 {\textbf{Marked}\\\textbf{absorbers and}\\\textbf{local tools}\\Theorem~\ref{thm:new:marked-relative-absorber}\\Lemmas~\ref{lem:local:marked-hub-absorbers}, \ref{lem:new:marked-endpoint-counts}\\and~\ref{lem:completion:marked-local-extensions}};
\node[tall,fill=blue!8] (IIIo) at (6.6,0)
 {\textbf{Ordinary}\\\textbf{completion}\\cover-down step\\(Lemma~\ref{lem:completion:ordinary-cover-down})\\Lemmas~\ref{lem:completion:ordinary-vortex}, \ref{lem:completion:ordinary-absorbers}\\Proposition~\ref{prop:completion:ordinary-construction}};
\node[tall,fill=orange!12] (IIIm) at (6.6,-5.5)
 {\textbf{Marked}\\\textbf{completion}\\cover-down step\\(Lemma~\ref{lem:completion:marked-cover-down})\\Lemmas~\ref{lem:completion:marked-vortex}, \ref{lem:completion:marked-absorbers}\\Proposition~\ref{prop:completion:marked-construction}};
\node[tall,fill=blue!8] (IVo) at (9.9,0)
 {\textbf{Ordinary}\\\textbf{preparation}\\Proposition~\ref{prop:family:ordinary-preparation}\\(Section~\ref{sec:family:ordinary-preparation})};
\node[mid,fill=gray!10] (IVs) at (9.9,-2.75)
 {Lemma~\ref{lem:family:single-copy} (Section~\ref{sec:family:single-copy-proof})\\Lemma~\ref{lem:family:partition} (Section~\ref{sec:family:partition})};
\node[tall,fill=orange!12] (IVm) at (9.9,-5.5)
 {\textbf{Long-cycle}\\\textbf{preparation}\\Proposition~\ref{prop:family:long-preparation}\\(Section~\ref{sec:family:long-preparation})};
\node[mid,thick] (T7) at (13.2,-2.75)
 {\textbf{Theorem~\ref{thm:family:fixed-set}}};
\node[mid,thick] (T1) at (13.2,-5.5)
 {\textbf{Theorem~\ref{thm:new:prescribed-factor}}\\with\\Proposition~\ref{prop:four:lower}};
\draw[arrow] (Io.north) -- ++(0,0.35) -| ([xshift=-5mm]IIIo.north);
\draw[arrow] (Im.south) -- ++(0,-0.35) -| ([xshift=-5mm]IIIm.south);
\draw[arrow] (IIo) -- (IIIo);
\draw[arrow] (IIm) -- (IIIm);
\draw[arrow] (IIs) -- (IIIo);
\draw[arrow] (IIs) -- (IIIm);
\draw[arrow] (IIIo) -- (IVo);
\draw[arrow] (IIIm) -- (IVm);
\draw[arrow] (IVo) -- (IVs);
\draw[arrow] (IVm) -- (IVs);
\draw[arrow] (IVo) -- (T7);
\draw[arrow] (IVs) -- (T7);
\draw[arrow] (IVm) -- (T7);
\draw[arrow] (T7) -- (T1);
\draw[arrow,dashed] (hI.north) -- ++(0,0.3) -| node[pos=0.25,above,font=\scriptsize]
 {Theorems~\ref{thm:four:dense-spread} and~\ref{thm:four:successor-kernel}} (hIV.north);
\end{tikzpicture}
\caption{How the main results depend on one another. An arrow from one box
to another means that results in the first box are used in the proofs of
results in the second. In Parts~\ref{part:common-tools}--\ref{part:completion}, the upper boxes
concern ordinary wheels and the lower boxes marked wheels. In Part~\ref{part:main-proof}, they
concern the ordinary class and the long class. The middle boxes concern both.
The dashed arrow indicates that
Theorems~\ref{thm:four:dense-spread} and~\ref{thm:four:successor-kernel}
are also used directly in the proofs of
Propositions~\ref{prop:family:ordinary-preparation}
and~\ref{prop:family:long-preparation}. Supporting lemmas, such as those of
Sections~\ref{sec:four:local-intervals} and~\ref{sec:four:subgraph-estimates}, are used in
several parts and are not shown. Both preparations also use results of
Sections~\ref{sec:family:reconstruction}, \ref{sec:family:embedding}
and~\ref{subsec:preparation:shared-candidates}, and the long-cycle
preparation also uses those of Section~\ref{sec:family:orientations}.}
\label{fig:overview:dependencies}
\end{figure}

\paragraph{Where the degree hypothesis is used.}
The consequence that the degree $D_0$ of $P$ exceeds $n/2$ by a fixed
fraction of $n$ suffices for parts of the proof, such as the partition of
$E(P)$, the greedy stage, the construction of the weights for marked wheels and
the completion in the long class (Theorem~\ref{thm:four:successor-kernel} and
Proposition~\ref{prop:completion:marked-construction}). Beyond this
consequence, the degree hypothesis enters the proof only through the thresholds
$\delta_{C_r}$, in two ways. First,
through the inequality $\delta^*_{C_r}\le\delta_{C_r}$
(Section~\ref{sec:overview:most-complement}), where $\delta^*_{C_r}$ is the
minimum degree threshold for fractional $C_r$-decompositions, it gives the balanced
fractional $C_r$-decompositions of $P$ that supply the cycle weights for the
packing, for each length $r$ used for unmarked wheels. In an ordinary class, with
$r=r_*$, it also gives the balanced fractional $C_r$-decompositions that supply
the cycle weights for the cover-down steps, namely those of the graphs that $P$
induces on each set of the vortex and on such a set without the next set or
without the set after the next one. It also gives the fractional
decompositions of $P[X]$ and $P[X]-e$ used in the unit corrections
(Section~\ref{sec:overview:completion}). Second, through
$\delta_{C_{r_*}}\ge\tau_{r_*}\ge1-1/k_{r_*}$, with $\tau_r$ as in
Section~\ref{subsec:cycle_decomp}, it gives the common neighbors that the
completion in an ordinary class needs for sets of at most $k_{r_*}$ vertices
(Section~\ref{sec:intro:proof-ideas}), where $k_3=4$, $k_4=3$ and $k_r=2$ for
$r\ge5$. For triangles, $\delta_{C_3}\ge3/4$ is also used in the correction of
the spoke loads (Section~\ref{sec:four:relative-weights}) and in the triangle
factors that the cover-down steps use at rim vertices outside the next pair
(Section~\ref{sec:overview:completion}), so the lower bounds
$\delta_{C_3}\ge3/4$ and $\delta_{C_4}\ge2/3$ are used in the construction,
not only as sharpness examples.

\Needspace{10\baselineskip}
\paragraph{The order of the choices within one class.}
For one class, the main choices described in
Sections~\ref{sec:overview:assembly}--\ref{sec:overview:absorbers} are made in
the following order.
\begin{enumerate}[label=\textup{(\roman*)}]
\item Before sampling: the permutation $\pi$, the vortex, the candidate wheels
and their weights, the initial wheel weights of the cover-down steps, the list
of prescribed vertices and edges for the estimates on $\mathcal B$ and, in an
ordinary class, the reserved cycles.
\item Sampling: the class graph $S^0$, the states of its edges and of the pairs
$vu$ together with the successor intervals at each hub, the directions of the
edges of $S^0$ and, in the long class, the types of the edges assigned to
completion or packing. These determine the random completion subgraph $\mathcal B$.
\item Right after sampling: the absorbers inside $\mathcal B$. Their union
$\mathcal A$ determines the set $A$ of Section~\ref{sec:overview:assembly}.
\item Lemma~\ref{lem:family:partition}: the $2|U|$-regular graph $S$
satisfying the conditions~\eqref{eq:overview:preparation-conditions} of
Section~\ref{sec:overview:assembly}, chosen together with
the graphs of the other classes.
\item For this $S$: in the long class, the orientation of $S$ with equal in- and
outdegrees at every vertex, then the approximate packing, the paths assigned
to the packing intervals and, in the long class, the reserved paths, all with
their prescribed images, then the greedy stage and, in the long class, the type
changes. These give the completion host $\mathcal R$.
\item The cover-down steps along the vortex, followed by a decomposition of the
union of $\mathcal A$ and the final remainder
(Section~\ref{sec:overview:absorbers}).
\end{enumerate}

\paragraph{Organization of the proof.}
Section~\ref{sec:notation} fixes notation and terminology, and
Section~\ref{sec:preliminaries} collects probabilistic and matching tools.
Section~\ref{sec:lower-bounds} proves Proposition~\ref{prop:four:lower}.
Section~\ref{sec:main:reduction} states the preparation propositions and
Lemmas~\ref{lem:family:single-copy} and~\ref{lem:family:partition}, and
Section~\ref{sec:family:conclusion} derives
Theorem~\ref{thm:new:prescribed-factor} from them and proves
Corollaries~\ref{cor:new:factor-consequences}
and~\ref{cor:resolvable_threshold}.
Part~\ref{part:common-tools}
(Sections~\ref{sec:four:bounded-cycle-weights}--\ref{sec:four:approximate-packings})
constructs the weights on cycles, paths and wheels, corrects their loads,
and provides the approximate packings used in the cover-down steps.
Part~\ref{part:covering-absorbers}
(Sections~\ref{sec:selection}--\ref{sec:four:marked-absorber}) proves the
results on cycle factors, provides the other tools for covering edges and
spokes in the cover-down steps, and constructs the absorbers. Part~\ref{part:completion}
(Sections~\ref{sec:completion:bounded}--\ref{sec:completion:proof}) carries out
the completion by iterative absorption, and Part~\ref{part:main-proof}
(Sections~\ref{sec:family:reconstruction}--\ref{sec:family:partition}) proves
the preparation propositions and Lemmas~\ref{lem:family:single-copy}
and~\ref{lem:family:partition}. The appendices contain the proofs of some
lemmas and theorems stated earlier, and the glossary at the end of the paper
lists the main definitions and notation with the pages where they are defined.

Section~\ref{subsec:completion:along-vortex} derives
Propositions~\ref{prop:completion:ordinary-construction}
and~\ref{prop:completion:marked-construction} from the cover-down lemma
(Lemmas~\ref{lem:completion:ordinary-vortex}
and~\ref{lem:completion:marked-vortex}) and
from Lemmas~\ref{lem:completion:ordinary-absorbers}
and~\ref{lem:completion:marked-absorbers} on the absorbers, and
Section~\ref{sec:completion:proof} proves these lemmas. As described in
Section~\ref{sec:overview:rest-complement}, the wheel decompositions that
Propositions~\ref{prop:completion:ordinary-construction}
and~\ref{prop:completion:marked-construction} provide complete the reserved
cycles and, through
Lemma~\ref{lem:reconstruction:paths}, the reserved paths, and so give the
preparation propositions.
Figure~\ref{fig:overview:dependencies} shows how the main results of
Parts~\ref{part:common-tools}--\ref{part:main-proof} combine to prove
Theorem~\ref{thm:family:fixed-set}, the version of
Theorem~\ref{thm:new:prescribed-factor} in which $n_0$ may also depend on
$\mathcal S$, and Section~\ref{sec:family:conclusion} deduces
Theorem~\ref{thm:new:prescribed-factor} from it.

\section{Notation and terminology}\label{sec:notation}

\subsection{Sets, graphs and embeddings}\label{subsec:notation:graphs}

For an integer $k\ge0$, we write $[k]:=\{1,\ldots,k\}$, with $[0]:=\varnothing$.
We take $\mathbb N:=\{1,2,\ldots\}$ and use the standard notation
$\mathbb Z,\mathbb R$, $A\mathbin{\dot\cup} B$, $A\triangle B$ and
$\binom{A}{k}$. Empty sums and products are zero and one,
respectively. All logarithms are natural.

All graphs and digraphs are finite and simple unless stated otherwise.
Loops occur only in the proofs of
Theorems~\ref{thm:new:ordinary-relative-absorber}
and~\ref{thm:new:marked-relative-absorber}.
In a multigraph, degrees count edge multiplicities, with each loop
contributing two. For a graph $G$, we write $V(G)$ and $E(G)$
for its vertex and edge sets, $|G|:=|V(G)|$, $e(G):=|E(G)|$,
and $\operatorname{Comp}(G)$ for its connected components, regarded
as subgraphs. We write $xy$ for the unordered edge $\{x,y\}$.
For a simple graph $G$, $v\in V(G)$ and $S\subseteq V(G)$, let
\begin{equation*}
 N_G(v):=\{x\in V(G):vx\in E(G)\},\qquad
 N_G(v;S):=N_G(v)\cap S,\qquad d_G(v;S):=|N_G(v;S)|.
\end{equation*}
We use
$d_G(v),\delta(G),\Delta(G)$ for the degree, minimum degree and
maximum degree. For $S\subseteq V(G)$, our common and union
neighborhood notation is
\begin{equation*}
 N_G(S):=\bigcap_{v\in S}N_G(v),\qquad
 \Gamma_G(S):=\bigcup_{v\in S}N_G(v).
\end{equation*}
The empty intersection is the ambient vertex set, and the empty
union is empty. The graph subscript is omitted only when the graph
has been specified. 

For $S\subseteq V(G)$, let $G[S]$ be the induced subgraph on $S$.
For disjoint $S,T\subseteq V(G)$, let $G[S,T]$ have vertex parts
$S,T$ and edge set $\{xy\in E(G):x\in S,\ y\in T\}$, and let
$e_G(S,T):=|\{(s,t)\in S\times T:st\in E(G)\}|$, where in a multigraph each pair
is counted with the multiplicity of $st$. Thus $e_G(S,T)=e(G[S,T])$.
If $F$ is a subgraph of $G$, then $G-F$ has vertex set $V(G)$
and edge set $E(G)\setminus E(F)$. For an edge set $D\subseteq E(G)$,
we similarly write $G-D$ for the spanning graph with edge set
$E(G)\setminus D$. For a simple graph $G$ and a set $D$ of vertex pairs, we also write
$G-D$ for $G-(D\cap E(G))$, and $G-F$ for $G-E(F)$ when $F$ is a simple graph.
Deleting a vertex set also deletes its incident edges.
Unions, intersections and differences of graphs with specified
vertices refer to their edge sets unless stated otherwise.
For a family $\mathcal F$ of subgraphs, $\bigcup\mathcal F$
is their edge union, counting each edge once.
The~\emph{star} $E_G(v)$ is the set of edges incident to $v \in V(G)$.

An\phantomsection\label{gls:labeled-embeddings-of-absorber-templates:embedding-convention}~\emph{embedding} is an injective homomorphism.
In typed or directed graphs, embeddings preserve the specified types and directions. A~\emph{rooted} graph has
specified vertices, called roots, whose images are prescribed. A~\emph{rooted embedding} is an embedding that extends that map. The other vertices are called~\emph{free}. The images of the roots and of the free vertices under a rooted embedding are also called the roots and the free vertices of the embedded copy.

Paths and cycles are simple, and their lengths count edges.
We write $\mathcal C_r(G)$ for the copies of $C_r$ in $G$,
without a chosen orientation or starting point unless specified.
A\phantomsection\label{gls:cycle-decomposition-and-resolvability:packings-factors}~\emph{packing} consists of edge-disjoint copies. A~\emph{factor}
consists of vertex-disjoint copies covering the specified vertex set.

\subsection{Asymptotic notation and hierarchies of constants}

We use the standard asymptotic notation $O,\Omega,o,\Theta$.
The implicit constants may depend only on the fixed parameters of
the relevant assertion. Subscripts specify dependencies when needed.
The\phantomsection\label{gls:interval-error-notation} notation $a\pm b$ means $[a-b,a+b]$, and equality to such
an expression asserts membership in that interval. In particular,
$(1\pm\epsilon)a=[(1-\epsilon)a,(1+\epsilon)a]$ for $a\ge0$.
An event holds \emph{with high probability} if its probability tends
to one as the graph order tends to infinity, with the stated constants
fixed. We write this probability as $1-o(1)$.

We\phantomsection\label{gls:hierarchy-of-constants} use $\ll$ to denote a hierarchy of constants, as follows.\footnote{This use of $\ll$ differs from its use for asymptotic comparison, such as $a=O(b)$.}
Let $\mathbf x_i=(x_{i,1},\ldots,x_{i,n_i})$ be a vector of
positive real parameters, where $n_i\ge1$ for $i\in[k]$.
The notation
\begin{equation*}
    0<x_{k,1},\ldots,x_{k,n_k} \ll x_{k-1,1},\ldots,x_{k-1,n_{k-1}} \ll\cdots\ll x_{1,1},\ldots,x_{1,n_1}
\end{equation*}
means that the parameters are chosen from right to left.
More precisely, there are positive functions
$\delta_i=\delta_i(\mathbf x_1,\ldots,\mathbf x_{i-1})$ for
$2\le i\le k$, each~\emph{nondecreasing} in every coordinate,
such that the subsequent assertion holds for every
choice of $\mathbf x_1,\ldots,\mathbf x_k$ satisfying
$0<x_{i,j}\le\delta_i(\mathbf x_1,\ldots,\mathbf x_{i-1})$
for all $2\le i\le k$ and $j\in[n_i]$.

All parameters satisfy their stated domain restrictions, such as $p\in(0,1]$ and integrality of order parameters. 
When several hierarchies occur in one assertion, they are interpreted jointly. Their thresholds may also depend on parameters fixed earlier in the assertion, but are uniform over any subsequent inputs.
A proof may choose new constants between those of its statement. The thresholds of the statement are then taken small enough for these choices.

\Needspace{7\baselineskip}
\subsection{Extended graphs, wheels and divisibility}
\label{sec:notation:wheels}

An\phantomsection\label{gls:extended-graph-ordinary-untyped} \emph{extended graph} is a tuple $\mathcal G=(V,U,R,H)$,
where $V,U$ are disjoint sets, $R$ is a simple graph on $V$, called its
\emph{rim graph}, and $H$ is a simple bipartite graph with parts $V,U$, called its
\emph{spoke graph}.
Its vertex set is $V(\mathcal G) := V \mathbin{\dot\cup} U$, and its edge set is $E(\mathcal G) := E(R)\mathbin{\dot\cup} E(H)$.
When the vertex parts are fixed, we also write $\mathcal G=(R,H)$.

An\phantomsection\label{gls:extended-subgraph-and-induced-restriction-ordinary} extended graph $\mathcal G'=(V',U',R',H')$ is an
\emph{extended subgraph} of $\mathcal G$ if $V'\subseteq V$,
$U'\subseteq U$, and both $R'$ and $H'$ are subgraphs of $R$
and $H$, respectively. We write $\mathcal G'\subseteq\mathcal G$.

Let\phantomsection\label{gls:wheel-rim-hub-and-spokes} $r\ge3$ be an integer. An \emph{$r$-wheel} consists of a cycle
of length $r$, called its \emph{rim}, a distinguished vertex outside
that cycle, called its \emph{hub}, and the $r$ edges joining the
hub to the cycle vertices, called its \emph{spokes}.
For $C\in\mathcal C_r(R)$ and $u\in U$ with
$V(C)\subseteq N_H(u)$, we write $W(C,u)$ for the wheel with
rim $C$, hub $u$, and spoke set $\{uv:v\in V(C)\}$.
An \emph{$r$-wheel in $\mathcal G$} is a wheel of this form.
Copies and embeddings preserve its distinguished hub and the roles of its rim edges and spokes.
The hub of a $3$-wheel remains distinguished even though its underlying graph is $K_4$.

An\phantomsection\label{gls:ordinary-wheel-packings-and-decompositions} \emph{$r$-wheel packing} in $\mathcal G$ is a family of
edge-disjoint $r$-wheels in $\mathcal G$. It is an~\emph{$r$-wheel decomposition} if their edge sets partition
$E(\mathcal G) = E(R)\mathbin{\dot\cup} E(H)$.

We\phantomsection\label{gls:ordinary-wheel-divisibility} call $\mathcal G$~\emph{$r$-wheel-divisible} if $d_R(v)=2d_H(v)$ for all $v \in V$ and $r\mid d_H(u)$ for all $u \in U$. These conditions are necessary for an $r$-wheel decomposition.

For\phantomsection\label{gls:extended-subgraph-and-induced-restriction-ordinary:induced} $S\subseteq V\cup U$, the induced extended subgraph $\mathcal G[S]$
retains the vertices in $S$ and the rim edges and spokes with both
endpoints in $S$. In particular, for $A\subseteq V$ and $B\subseteq U$, we have $\mathcal G[A\cup B]=(A,B,R[A],H[A,B])$.
For an extended subgraph $\mathcal G'=(V',U',R',H')\subseteq\mathcal G$,
we use the same notation, with vertex parts $S\cap V'$ and $S\cap U'$.
The equality $\mathcal G'[S]=\varnothing$ means only that this restriction has no edges.

\emph{Total degrees} in an extended graph $\mathcal G=(V,U,R,H)$ are
\begin{equation*}
 d_{\mathcal G}(x):=
 \begin{cases}d_R(x)+d_H(x),&x\in V,\\d_H(x),&x\in U.
 \end{cases}
\end{equation*}
Its maximum degree is the maximum of these total degrees.

\Needspace{6\baselineskip}
\subsection{Directed graphs, types and successor permutations}

For a directed graph $J$, we write $x\to y$, or $xy$, for
an arc with tail $x$ and head $y$, and we define
\begin{equation*}
 N_J^+(x):=\{y:x\to y\in E(J)\},\qquad
 N_J^-(x):=\{y:y\to x\in E(J)\}.
\end{equation*}

For $x\in V(J)$, the outdegree $d_J^+(x)$ and indegree $d_J^-(x)$
count arcs with tail $x$ and head $x$, respectively.
A directed graph is~\emph{balanced} if $d_J^+(v)=d_J^-(v)$ for
every vertex. For $S\subseteq V(J)$, let $N_J^\pm(x;S):=N_J^\pm(x)\cap S$.
The degrees $d_J^+(x;S)$ and $d_J^-(x;S)$ count, respectively, arcs from $x$ to $S$ and from $S$ to $x$, with multiplicity. When parallel arcs are allowed, degrees count multiplicity and neighborhoods are sets.

For\phantomsection\label{gls:bipartite-representation-of-a-digraph} a directed multigraph $R$, its bipartite representation
$D_R$ is the bipartite multigraph with parts $V(R)_{\rm out}$ and $V(R)_{\rm in}$, two
labeled copies of $V(R)$. Its edges are indexed by the arcs of $R$ through the bijection
\begin{equation}
 \beta_R:E(R)\longrightarrow E(D_R),\qquad
 \beta_R(e):=x_{\rm out}y_{\rm in}\quad\text{if $e$ has tail $x$ and head $y$}.
 \label{eq:digraph:bipartite-representation}
\end{equation}
Parallel arcs give distinct indexed edges of $D_R$.
Here, $x_{\rm out}$ and $x_{\rm in}$ denote the tail and head copies of $x$.
For $S\subseteq V(R)$, let $S_{\rm out}:=\{x_{\rm out}:x\in S\}$
and $S_{\rm in}:=\{x_{\rm in}:x\in S\}$.

An edge may carry a~\emph{type}, and adjacent edges may have the same type unless stated otherwise. 
We write $J^j$ for the subgraph of edges of type $j$.
Sampling a subgraph with probability $p$ means independent Bernoulli edge indicators with parameter $p$, unless a
different joint law is specified.

We extend the cyclic distance used by Keevash and Staden~\cite[Definition~3.2]{KeevashStaden2022} to permutations and use a strict inequality in the definition of separation.

\begin{definition}[Permutation distance and separation]\label{gls:permutation-distance-and-separation}
\label{def:new:permutation-intervals}
Let $b\ge0$ be an integer, let $V$ be finite, and let $\pi:V\to V$
be a permutation. The \emph{$\pi$-distance} between $x,y\in V$ is
\begin{equation*}
 \operatorname{dist}_\pi(x,y):=\min\{|k|:k\in\mathbb Z,\ \pi^k(x)=y\},
 \qquad\min\varnothing:=\infty.
\end{equation*}
A set $S\subseteq V$ is \emph{$(b,\pi)$-separated} if
$\operatorname{dist}_\pi(x,y)>b$ for all distinct $x,y\in S$.
A tuple is $(b,\pi)$-separated if its entries are distinct and its entry set
is $(b,\pi)$-separated. The sets $S,T\subseteq V$ are $(b,\pi)$-separated from each other if $\operatorname{dist}_\pi(x,y)>b$ for every $(x,y)\in S\times T$.
\end{definition}

We\phantomsection\label{gls:shortest-permutation-cycle-and-separation-graph} define $L_\pi := \min\{|C|:C\text{ is a cycle of }\pi\}$, where $L_\pi := \infty$ if $V=\varnothing$.
For $A\subseteq V$ and $x,y\in A$, the distance $\operatorname{dist}_\pi(x,y)$ is computed using $\pi$ on $V$, even though the intermediate iterates of $\pi$ need not lie in $A$.

Let\phantomsection\label{gls:shortest-permutation-cycle-and-separation-graph:separation-graph} $F_{\pi,\le b}$ be the graph on $V$ joining distinct vertices at $\pi$-distance at most $b$, so that $E(F_{\pi,\le b})=\{xy\in\textstyle\binom{V}{2}: \operatorname{dist}_\pi(x,y)\le b\}$. Then $\Delta(F_{\pi,\le b})\le2b$, and a set $S\subseteq V$ is $(b,\pi)$-separated if and only if $F_{\pi,\le b}[S]$
is edgeless.

\subsection{Hypergraphs, fractional matchings and fractional decompositions}

A\phantomsection\label{gls:indexed-hypergraphs-and-incidence-map} finite multihypergraph is a triple
\begin{equation*}
 \mathcal H=(V(\mathcal H),E(\mathcal H),\iota_{\mathcal H}), \qquad \iota_{\mathcal H}:E(\mathcal H)\to 2^{V(\mathcal H)}\setminus\{\varnothing\},
\end{equation*}
where the vertex and edge sets are finite. Throughout, hypergraphs
may have~\emph{parallel} edges: distinct edges $h,h'$ are parallel if
$\iota_{\mathcal H}(h)=\iota_{\mathcal H}(h')$.
A hypergraph is~\emph{simple} if its incidence map is injective. In that
case its edges may be identified with their incident vertex sets.
We omit the subscript on $\iota_{\mathcal H}$ when the hypergraph is fixed.
It is~\emph{$r$-uniform} if $|\iota(h)|=r$ for every edge.

We define the~\emph{degree} of every vertex $v\in V(\mathcal H)$ and the~\emph{codegree} of every pair of distinct vertices $u,v\in V(\mathcal H)$ as follows:
\begin{equation*}
 d_{\mathcal H}(v):= |\{h\in E(\mathcal H):v\in\iota(h)\}|, \qquad d_{\mathcal H}(u,v):=|\{h\in E(\mathcal H):\{u,v\}\subseteq\iota(h)\}|.
\end{equation*}
Thus, degrees and codegrees count parallel edges separately.
We define the~\emph{maximum degree} $\Delta(\mathcal H) := \max_v d_{\mathcal H}(v)$, where a maximum over an empty set is taken to be zero.
A~\emph{matching} is a set $M\subseteq E(\mathcal H)$ such that $\iota(h)\cap\iota(h')=\varnothing$ for distinct $h,h'\in M$. We define $V(M) := \bigcup_{h\in M}\iota(h)$. The matching is called~\emph{perfect} if $V(M)=V(\mathcal H)$.

For a finite set $S$, let $\mathbb R^S$ be the set of real
functions on $S$. For $A\subseteq S$, let $\mathbf1_A\in
\mathbb R^S$ be its indicator function. We write
$\mathbf1_s:=\mathbf1_{\{s\}}$ for $s\in S$, and $\mathbf1:=\mathbf1_S$.
For a proposition $\mathsf P$, we write $\mathbf1_{\mathsf P}$
for its indicator, a scalar in $\{0,1\}$.
The domain of each indicator is specified by its use.
For $x,z\in\mathbb R^S$, let $\|z\|_\infty:=\max_{s\in S}|z(s)|$, $\|z\|_1:=\sum_{s\in S}|z(s)|$,
$\operatorname{supp}(z):=\{s\in S:z(s)\ne0\}$ and $\langle x,z\rangle:=\sum_{s\in S}x(s)z(s)$,
where $\|z\|_\infty:=0$ if $S=\varnothing$.
For $f \in \mathbb{R}^S$ and $A\subseteq S$, let $f(A) := \sum_{s\in A}f(s)$.

For\phantomsection\label{gls:weighted-hypergraph-degrees-and-fractional-matchings} $w:E(\mathcal H)\to\mathbb R$, we define the~\emph{weighted degree} and~\emph{weighted codegree} as follows.
\begin{equation*}
d_w^{\mathcal H}(v) :=\sum_{\substack{h\in E(\mathcal H)\\v\in\iota(h)}}w(h),
 \qquad
 d_w^{\mathcal H}(u,v):=\sum_{\substack{h\in E(\mathcal H)\\ \{u,v\}\subseteq\iota(h)}}w(h) \quad(u\ne v).
\end{equation*}
We omit the superscript when the hypergraph is fixed.
A\phantomsection\label{gls:weighted-hypergraph-degrees-and-fractional-matchings:fractional-matchings}~\emph{fractional matching} of $\mathcal H$ is a function $w:E(\mathcal H)\to\mathbb R_{\ge0}$ with $d_w(v)\le1$ for every vertex. It is a~\emph{perfect fractional matching} if $d_w(v)=1$ for all $v \in V(\mathcal{H})$.

Let\phantomsection\label{gls:fractional-decomposition-with-capacities} $F,G$ be graphs with $E(F)\ne\varnothing$. We define $\mathcal C_F(G) := \{F'\subseteq G:F'\cong F\}$, where copies are subgraphs rather than vertex embeddings counted with multiplicity.
A~\emph{fractional $F$-decomposition} of $G$ is a function $\omega:\mathcal C_F(G)\to\mathbb R_{\ge0}$ satisfying
\begin{equation*}
 \sum_{\substack{F'\in\mathcal C_F(G)\\e\in E(F')}}\omega(F')=1 \qquad(e\in E(G)).
\end{equation*}
For a family $\mathcal C$ of cycles in $G$ and $w:\mathcal C\to\mathbb R$,
double counting gives
\begin{equation*}
 2\sum_{\substack{C\in\mathcal C\\v\in V(C)}}w(C)
 =\sum_{e\in E_G(v)}\sum_{\substack{C\in\mathcal C\\e\in E(C)}}w(C)
 \qquad(v\in V(G)).
\end{equation*}

\subsection{Typed extended graphs and marked wheels}

Graphs\phantomsection\label{gls:untyped-unmarked-and-marked} and wheels without edge types, including the extended graphs and wheels
of Section~\ref{sec:notation:wheels}, are called \emph{untyped} or \emph{ordinary}.
Throughout this subsection, $\pi$ is a fixed permutation of a finite set $V^{\rm amb}$,
and $U,U'$ denote finite sets disjoint from $V^{\rm amb}$.
The marked wheels below follow the successor encoding of Keevash and
Staden~\cite{KeevashStaden2022} (Section~\ref{sec:writing:factor-overview}),
with $\pi(x)$ as the successor of $x$.

\begin{definition}[Typed arcs, typed spokes and physical images]
Let $K$ be a formal symbol, used as a type.
We write $(x\to y,j)$ for a triple $(x,y,j)\in V^{\rm amb}\times V^{\rm amb}\times\{0,K\}$ and
$(xu,j)$ for a triple $(x,u,j)\in V^{\rm amb}\times U\times\{0,K\}$.
In either case, the third coordinate $j$ is the~\emph{type} of the triple.
A\phantomsection\label{gls:typed-arcs-and-spokes}~\emph{typed arc} is a triple $(x\to y,j)$ with $x\ne y$, and with $x\ne\pi(y)$ if $j=K$.
A~\emph{typed spoke} is any triple $(xu,j)$.
For a typed arc or spoke $e$, we write $\operatorname{type}(e)$ for its type.
A\phantomsection\label{gls:untyped-unmarked-and-marked:types} typed arc or spoke is~\emph{unmarked} if its type is $0$
and~\emph{marked} if its type is $K$.

The\phantomsection\label{gls:physical-image} \emph{physical image map} $\operatorname{phys}$, with values in $2^{V^{\rm amb}\cup U}$,
is defined on all triples $(x\to y,j)$ and $(xu,j)$ by
\begin{equation}
 \operatorname{phys}(e):=
 \begin{cases}
  \{x,y\},&e=(x\to y,0),\\
  \{x,\pi(y)\},&e=(x\to y,K),\\
  \{x,u\},&e=(xu,j),\quad j\in\{0,K\}.
 \end{cases}
 \label{eq:physical:image-map}
\end{equation}
Thus every typed arc has a physical image with two elements.
For a finite set $\mathcal E$ of typed arcs or spokes, we define $\operatorname{phys}(\mathcal E) :=\{\operatorname{phys}(e):e\in\mathcal E\}$.
Distinct elements of $\mathcal E$ may have the same physical image, so $\operatorname{phys}(\mathcal E)$ can have fewer elements than $\mathcal E$.

The\phantomsection\label{gls:auxiliary-endpoints-and-arcs} \emph{auxiliary endpoints} of a typed arc $(x\to y,j)$ and of a typed spoke $(xu,j)$
are $x,y$ and $x,u$,
respectively. Those of an untyped edge, arc or spoke are its endpoints. Typed arcs are also called~\emph{auxiliary arcs}, in contrast with their physical images.
\end{definition}

\begin{definition}[Typed extended graphs]\label{gls:typed-extended-graph}
Let $V \subseteq V^{\rm amb}$. Let $R^0,R^K$ be digraphs on $V$ such that $x\ne\pi(y)$ for every arc $x\to y$ of $R^K$,
and let $H^0,H^K$ be edge-disjoint bipartite graphs with parts $V,U$.
The arcs of $R^j$ and the edges of $H^j$ have type $j$, and we write $(x\to y,j)$ for an arc $x\to y$ of $R^j$
and $(xu,j)$ for an edge $xu$ of $H^j$. As digraphs have no loops, every such arc is a typed arc.
We call $\mathcal Q:=(R^0,R^K,H^0,H^K)$ a~\emph{typed extended graph} on $(V,U,\pi)$,
with \emph{rim graphs} $R^0,R^K$ and \emph{spoke graphs} $H^0,H^K$.
When displaying the vertex parts, we also write
$\mathcal Q=(V,U,R^0,R^K,H^0,H^K)$.

Let $R:=R^0\mathbin{\dot\cup} R^K$ and $H:=H^0\mathbin{\dot\cup} H^K$ be the disjoint unions,
in which every arc and every spoke keeps its type.
Thus $R$ is a directed multigraph in which an arc $x\to y$ occurs at most once with each type,
and degrees in $R$ count both types, so $d_R^\pm=d_{R^0}^\pm+d_{R^K}^\pm$.
The vertex set of $\mathcal Q$ is $V(\mathcal Q):=V\mathbin{\dot\cup} U$, and its edge set is
$E(\mathcal Q):=E(R)\mathbin{\dot\cup} E(H)$.
The physical image of an arc or spoke $e$ of $\mathcal Q$ is $\operatorname{phys}(e)$,
as given by \eqref{eq:physical:image-map}.
\end{definition}

\begin{definition}[Typed extended subgraphs and restrictions]\label{gls:typed-extended-subgraph-and-restriction}
Let $\mathcal Q=(R^0,R^K,H^0,H^K)$ be a typed extended graph on $(V,U,\pi)$.
A typed extended graph $\mathcal Q'=(R'^0,R'^K,H'^0,H'^K)$ on $(V',U',\pi)$
is a~\emph{typed extended subgraph}, or simply an~\emph{extended subgraph}, of $\mathcal Q$
if $V'\subseteq V$, $U'\subseteq U$, and $R'^j$ and $H'^j$ are subgraphs of $R^j$ and $H^j$, respectively, for each $j\in\{0,K\}$.
We write $\mathcal Q'\subseteq\mathcal Q$.
For every arc or spoke $e$ of $\mathcal Q'$, its physical
image is computed using the same ambient permutation $\pi$.

For $A\subseteq V$ and $B\subseteq U$, the restriction
\begin{equation*}
 \mathcal Q[A\cup B] := (R^0[A],R^K[A], H^0[A,B],H^K[A,B])
\end{equation*}
is a typed extended subgraph of $\mathcal Q$ on $(A,B,\pi)$.
The notation $\mathcal Q[A\cup B]=\varnothing$ means that all four component edge sets are empty.
For $\mathcal Q'\subseteq\mathcal Q$ on $(V',U',\pi)$, we write $\mathcal Q'[A\cup B]$ for $\mathcal Q'[(A\cap V')\cup(B\cap U')]$.
\end{definition}

\begin{definition}[Physical edge sets and physical injectivity]\label{gls:physical-edge-sets}\label{def:ephys}
For a directed multigraph $F$ whose arcs are typed arcs,
or a bipartite graph $F$ whose edges are typed spokes,
let $E_{\rm phys}(F):=\operatorname{phys}(E(F))$.
For a typed extended graph $\mathcal Q$, with $R$ and $H$ as in
Definition~\ref{gls:typed-extended-graph}, let
$E_{\rm phys}(\mathcal Q):=E_{\rm phys}(R)\mathbin{\dot\cup} E_{\rm phys}(H)$.
We\phantomsection\label{gls:physical-injectivity} call $\mathcal Q$~\emph{physically injective} if distinct arcs of $R$ have distinct physical images.

For an untyped graph or digraph $F$, we define directly $E_{\rm phys}(F):=\{\{x,y\}:xy\in E(F)\}$.
\end{definition}

\begin{definition}[Marked directed cycles and marked wheels]
A\phantomsection\label{gls:unmarked-and-marked-directed-cycles-marked-head}~\emph{typed directed cycle} is a directed cycle whose arcs are typed arcs.
It is \emph{marked} if exactly one of its arcs has type $K$.
For\phantomsection\label{gls:marked-head} a marked directed cycle $C$, the head $y_C$ of its type-$K$ arc is its~\emph{marked head}, and we let
\begin{equation*}
 t_C(v):=
 \begin{cases}
 K,&v=y_C,\\
 0,&v\in V(C)\setminus\{y_C\}.
 \end{cases}
\end{equation*}

Let\phantomsection\label{gls:marked-wheels} $c\ge3$.
A~\emph{marked $c$-wheel} consists of a marked directed $c$-cycle $C$ with $|\operatorname{phys}(E(C))|=c$,
called its \emph{auxiliary rim}, a hub $u\in U$, and the typed spokes $(vu,t_C(v))$ for $v\in V(C)$.
It is denoted by $W(C,u)$, and we identify it with the pair $(C,u)$.
The spoke of $W(C,u)$ at $y_C$ is marked, and its other spokes are unmarked.
We regard $W=W(C,u)$ as a typed extended graph on $(V(C),\{u\},\pi)$, so $E(W)$ consists of
the typed arcs and spokes of $W$, and
$E_{\rm phys}(W)=E_{\rm phys}(C)\mathbin{\dot\cup}\{\{v,u\}:v\in V(C)\}$.

Let $\mathcal Q=(R^0,R^K,H^0,H^K)$ be a typed extended graph on $(V,U,\pi)$, and let $R$ be as in
Definition~\ref{gls:typed-extended-graph}.
A \emph{marked $c$-wheel in $\mathcal Q$} is a marked $c$-wheel $W(C,u)\subseteq\mathcal Q$, that is, one such that
$C$ is a cycle in $R$, $u\in U$, and $uv\in E(H^{t_C(v)})$ for every $v\in V(C)$. We define
\begin{equation*}
 \mathcal W_c^K(\mathcal Q):=\{(C,u):W(C,u)\text{ is a marked $c$-wheel in }\mathcal Q\}.
\end{equation*}
\end{definition}
Write the auxiliary rim of a marked $c$-wheel as $C=(x_0,x_1,\ldots,x_{c-1},x_0)$ with $x_0=y_C$,
so that its type-$K$ arc is $x_{c-1}\to x_0$.
Then $\operatorname{phys}(E(C))$ consists of the pairs of consecutive terms of the sequence
$x_0,x_1,\ldots,x_{c-1},\pi(x_0)$, which is a simple path of length $c$ if and only if $\pi(x_0)\notin V(C)$.

\begin{definition}[Marked wheel packings and decompositions]\label{gls:typed-wheel-packings-and-decompositions}
Let $\mathcal Q$ be a typed extended graph and let $c \geq 3$.
A~\emph{marked $c$-wheel packing} in $\mathcal Q$ is a subfamily $\mathcal P\subseteq\mathcal W_c^K(\mathcal Q)$
such that $E_{\rm phys}(W)\cap E_{\rm phys}(W')=\varnothing$ for all $W \ne W' \in \mathcal P$.
Such a packing is a~\emph{marked $c$-wheel decomposition}
if $\bigcup_{W\in\mathcal P} E_{\rm phys}(W) = E_{\rm phys}(\mathcal Q)$.
If $\mathcal Q$ is physically injective, as it is in every application
of these decompositions in this paper, the wheels also partition
its arcs and spokes.
\end{definition}

\begin{definition}[Marked wheel divisibility]\label{gls:marked-wheel-divisibility}\label{def:marked-wheel-divisibility}
Let $c\ge3$ be an integer and let $V,U$ be disjoint sets. Let $R^0,R^K$ be digraphs on $V$,
let $H^0,H^K$ be bipartite graphs with parts $V,U$, and write $\mathcal Q:=(R^0,R^K,H^0,H^K)$,
$R:=R^0\mathbin{\dot\cup}R^K$ and $H:=H^0\mathbin{\dot\cup}H^K$.
The disjoint unions keep the arcs and spokes of the two types apart, so
$d_R^\pm=d_{R^0}^\pm+d_{R^K}^\pm$ and $d_H=d_{H^0}+d_{H^K}$.
We call $\mathcal Q$ \emph{marked $c$-wheel-divisible} if
\begin{equation*}
 d_R^+(v)=d_R^-(v)=d_H(v),\quad d_{R^K}^-(v)=d_{H^K}(v)\quad(v\in V),\qquad
 d_{H^0}(u)=(c-1)d_{H^K}(u)\quad(u\in U).
\end{equation*}
Equivalently,\phantomsection\label{gls:unrestricted-marked-completion-differences} the four \emph{balance differences} of $\mathcal Q$, defined for $v\in V$ and $u\in U$ by
\begin{equation*}
\begin{aligned}
 a^+(v)&:=d_R^+(v)-d_H(v),&
 a^-(v)&:=d_R^-(v)-d_H(v),\\
 a^K(v)&:=d_{R^K}^-(v)-d_{H^K}(v),&
 a^{\rm hub}(u)&:=d_{H^0}(u)-(c-1)d_{H^K}(u),
\end{aligned}
\end{equation*}
all vanish.
\end{definition}
As for ordinary wheels, these conditions are necessary for a physically injective typed extended graph
to have a marked $c$-wheel decomposition.

\section{Preliminaries}\label{sec:preliminaries}

\subsection{Probabilistic tools}

\begin{theorem}[McDiarmid's bounded-differences inequality]
\label{thm:prelim:bounded-differences}
Let $m\ge0$ be an integer, let $t>0$, and let $b_1,\ldots,b_m\ge0$.
Let $\mathcal X_1,\ldots,\mathcal X_m$ be finite nonempty sets,
let $\xi_i$ be independent random variables taking values in $\mathcal X_i$,
and let $f:\prod_{i=1}^m\mathcal X_i\to\mathbb R$ be a function.
Let $X:=f(\xi_1,\ldots,\xi_m)$.
Suppose $|f(x)-f(y)|\le b_i$ whenever $x,y$ differ only in coordinate $i$.
If $\sum_{i=1}^m b_i^2>0$, then
\begin{equation*}
 \Pr(|X-\mathbb EX|\ge t)
 \le2\exp\left(-\frac{2t^2}{\sum_{i=1}^m b_i^2}\right).
\end{equation*}
\end{theorem}
This is the independent-product bounded-differences inequality
of McDiarmid~\cite{McDiarmid1989}. See also~\cite[Lemma~5.3]{KeevashStaden2022}.

The following Chernoff bounds follow from the estimates of Hoeffding~\cite[Section~2]{Hoeffding1963}.
The version for sampling without replacement follows from
\cite[Section~6, Theorem~4]{Hoeffding1963}.

\begin{lemma}[Chernoff bounds]
\label{lem:prelim:chernoff}
Let $m\ge0$ be an integer, and let $0<\varepsilon\le1$.
Let $X_1,\ldots,X_m$ be independent random variables in $[0,1]$,
and let $X:=\sum_{i=1}^mX_i$ and $\mu:=\mathbb EX$.
If $\mu>0$, then
\begin{equation*}
 \Pr(|X-\mu|\ge\varepsilon\mu)\le2\exp(-\varepsilon^2\mu/3),
 \qquad
 \Pr(X\ge t)\le(e\mu/t)^t\quad(t\ge\mu).
\end{equation*}
The lower tail also satisfies $\Pr(X\le(1-\varepsilon)\mu)\le\exp(-\varepsilon^2\mu/2)$.
The same bounds hold when $V$ is a finite set, $A\subseteq V$,
$0\le r\le|V|$ is an integer, $S$ is a uniform random $r$-subset
of $V$, and $X:=|S\cap A|$.
\end{lemma}

\subsection{Concentration for subsets and partitions}

The following concentration bound applies to fixed-size samples, partitions, and independent products of these choices. An exchange in a subset removes
one element and adds another. An exchange in a partition interchanges the cell assignments of two elements.

\begin{lemma}
\label{lem:simp:product-sampling}
Let $m\ge0$ be an integer, let $t>0$, and let $b_1,\ldots,b_m\ge0$.
For every $i\in[m]$, let $S_i$ be a finite set of size $D_i$, and
let $\Omega_i$ be either $\binom{S_i}{r_i}$, where $0\le r_i\le D_i$,
or the set of ordered partitions $(C_1,\ldots,C_{m_i})$ of $S_i$
with $|C_j|=n_{i,j}$, where $n_{i,j}$ are nonnegative integers
summing to $D_i$. Let $X_i$ be independent uniform random elements
of $\Omega_i$, and let $f:\prod_i\Omega_i\to\mathbb R$.
Suppose one exchange in coordinate $i$ changes $f$ by at most $b_i$.
Let $s_i:=\min\{r_i,D_i-r_i\}$ in the subset case and $s_i:=D_i$
in the partition case, and let $V:=\sum_i s_i b_i^2$.
If $V>0$, then
\begin{equation*}
 \Pr\bigl(|f(X_1,\ldots,X_m)-\mathbb Ef(X_1,\ldots,X_m)|\ge t\bigr)
 \le2\exp(-2t^2/V),
\end{equation*}
and each one-sided tail is at most $\exp(-2t^2/V)$.
\end{lemma}

The lemma follows by applying McDiarmid's
martingale bounded-differences inequality~\cite[Theorem~6.7]{McDiarmid1989},
exposing, one element at a time, a uniform ordering for each partition and a
uniform ordered sample of size $s_i$ for each subset or its complement.
Given the exposed elements, interchanging two possible next elements pairs
equally likely completions that differ by at most one exchange in $X_i$, so
the conditional expectations of $f$ given these two next elements differ
by at most $b_i$.

\subsection{Matchings and prescribed degrees}

In a directed network, a flow assigns to each arc a nonnegative number
not exceeding its capacity, with equal total inflow and outflow at every
vertex other than the source and sink. Its value is the net outflow at
the source.

\begin{theorem}[Max-flow/min-cut theorem~{\cite{FordFulkerson1956,FordFulkerson1957}}]
\label{thm:prelim:max-flow-min-cut}
Let $D$ be a finite directed graph with distinct vertices $s,t$ and
capacities $c:E(D)\to\mathbb R_{\ge0}$. The maximum value of an
$s$--$t$ flow equals
\begin{equation*}
 \min_{\substack{S\subseteq V(D)\\s\in S,\ t\notin S}}
 \sum_{\substack{xy\in E(D)\\x\in S,\ y\notin S}}c(xy).
\end{equation*}
If $c$ is integer-valued, a maximum flow can be chosen integer-valued
on every arc.
\end{theorem}

\begin{definition}[Large-cut condition]\label{gls:large-cut-condition}
Let $0\le\delta<1/4$ and $h>0$.
Let $J$ be a bipartite multigraph with parts $A_1,A_2$ of sizes $a_1,a_2>0$.
We say that $J$ satisfies the $(\delta,h)$~\emph{large-cut condition} if
\begin{equation}
 e_J(X,Y)\ge h\min\{a_2|X|,a_1|Y|\}
 \quad\text{whenever } |X|/a_1+|Y|/a_2>1-2\delta,
 \label{eq:cuts:large}
\end{equation}
for all $X\subseteq A_1$ and $Y\subseteq A_2$.

We say a directed multigraph $R$ satisfies the $(\delta,h)$ large-cut
condition~\eqref{eq:cuts:large} if its bipartite representation does.
\end{definition}

\begin{lemma}\label{lem:pr:cut-stability}
Let $0\le\delta<1/4$, $h>0$ and $b\ge0$.
Let $J$ be a bipartite graph with parts $A_1,A_2$ of sizes $a_1,a_2>0$
satisfying the $(\delta,h)$ large-cut condition.
Let $F\subseteq J$ satisfy $\Delta(F)\le b$.
Let $h':=h-b/\min\{a_1,a_2\}$. If $h'>0$, then $J-F$ satisfies the
$(\delta,h')$ large-cut condition.
\end{lemma}
\begin{proof}
A cut loses at most $b\min\{|X|,|Y|\}$ edges, whereas
$\min\{a_2|X|,a_1|Y|\}\ge\min\{a_1,a_2\}\min\{|X|,|Y|\}$.
Subtracting this loss from the assumed cut bound gives the conclusion.
\end{proof}

\begin{lemma}
\label{lem:prelim:normalized-demands}
Let $h>0$, $0\le\delta<1/4$ and $M\ge0$.
Let $B$ be a bipartite graph with parts $X,Y$ of sizes $a,b>0$,
where $M\le hab/2$, and suppose
\begin{equation*}
 e_B(S,T)\ge hab\min\{|S|/a,|T|/b\}
 \quad(S\subseteq X,\ T\subseteq Y,\ |S|/a+|T|/b>1-2\delta).
\end{equation*}
Let $f:X\mathbin{\dot\cup} Y\to\mathbb R_{\ge0}$ satisfy $f(X)=f(Y)=M$ and
\begin{equation*}
 f(x)\in(1\pm\delta)M/a\quad(x\in X),\qquad
 f(y)\in(1\pm\delta)M/b\quad(y\in Y).
\end{equation*}
Then there is $q:E(B)\to[0,1]$ with
$\sum_{e\in E_B(v)}q(e)=f(v)$ for every $v\in X\mathbin{\dot\cup} Y$.
If $f$ is integer-valued, $q$ can be chosen in $\{0,1\}$.
\end{lemma}
\begin{proof}
Consider the directed network with vertex set $\{s_0,t_0\}\mathbin{\dot\cup} X\mathbin{\dot\cup} Y$
and arcs $s_0\to x$, $x\to y$ and $y\to t_0$ of capacities $f(x)$, $1$ and
$f(y)$, respectively, for $x\in X$, $xy\in E(B)$ and $y\in Y$.
Every $s_0$--$t_0$ cut has source side
$\{s_0\}\cup S\cup(Y\setminus T)$ for some $S\subseteq X$ and $T\subseteq Y$,
and its capacity is
\begin{equation*}
 f(X\setminus S)+e_B(S,T)+f(Y\setminus T)
 =M+e_B(S,T)-\bigl(f(S)+f(T)-M\bigr).
\end{equation*}
The cut has capacity at least $M$ whenever $f(S)+f(T)\le M$.
In the remaining case, set $\sigma:=|S|/a$ and $\tau:=|T|/b$.
The upper demand bounds then give
$\sigma+\tau>1/(1+\delta)\ge1-2\delta$.
Since $f(S),f(T)\le M$ and $M\le hab/2$, the assumed cut estimate yields
\begin{equation*}
 f(S)+f(T)-M\le\min\{f(S),f(T)\}
 \le(1+\delta)M\min\{\sigma,\tau\}
 \le hab\min\{\sigma,\tau\}\le e_B(S,T).
\end{equation*}
Thus every cut has capacity at least $M$.
The max-flow/min-cut theorem (Theorem~\ref{thm:prelim:max-flow-min-cut}) gives a flow of value $M$,
which saturates all arcs leaving $s_0$ and entering $t_0$ because
$f(X)=f(Y)=M$. Its values $q(xy)$ on the arcs $x\to y$ belong to $[0,1]$,
and flow conservation gives $\sum_{e\in E_B(v)}q(e)=f(v)$ at every
$v\in X\mathbin{\dot\cup} Y$. If $f$ is integer-valued, all capacities are integers,
so the same theorem gives an integral flow and hence $q(xy)\in\{0,1\}$.
\end{proof}

\begin{theorem}[Hall's theorem~{\cite{Hall1935}}]
\label{thm:prelim:hall}
Let $B$ be a bipartite graph with parts $X,Y$.
Then $B$ has a matching $M$ with $X\subseteq V(M)$ if and only if
$|\Gamma_B(S)|\ge|S|$ for every $S\subseteq X$.
\end{theorem}

\Needspace{6\baselineskip}
\subsection{Hypergraph matchings with prescribed weight sums}

The following consequence of Ehard, Glock and Joos~\cite[Theorem~1.2]{EGJ2020}
gives a matching that covers almost all vertices of each prescribed set
and approximates prescribed weighted sums.

\begin{lemma}[Weighted hypergraph matching]
\label{lem:new:weighted-resource-matching}
Let $r\ge2$ and $B\ge1$ be integers, and let $C_{\rm cg},a,\gamma>0$.
There exist $\eta_0>0$ and $n_0$, depending only on $r,B,C_{\rm cg},a,\gamma$,
such that the following holds for every $n\ge n_0$.
Let $\mathcal H$ be a hypergraph with $|V(\mathcal H)|\le n^B$
and $2\le|\iota_{\mathcal H}(h)|\le r$ for every $h\in E(\mathcal H)$.
Let $w:E(\mathcal H)\to\mathbb R_{\ge0}$ satisfy
\begin{equation*}
 1-\eta_0\le d_w(v)\le1+\eta_0\quad(v\in V(\mathcal H)),\qquad
 d_w(u,v)\le C_{\rm cg}/n\quad(u\ne v).
\end{equation*}
Let $\mathcal S\subseteq2^{V(\mathcal H)}$ have size at most $n^B$,
with $an\le|S|\le n^B$ for every $S\in\mathcal S$.
Let $\mathcal F$ be a family of at most $n^B$ functions
$g:E(\mathcal H)\to[0,1]$, and let
$W_g:=\sum_{h\in E(\mathcal H)}g(h)w(h)$. Suppose $W_g\ge an$ for every $g\in\mathcal F$.
Then there is a matching $M\subseteq E(\mathcal H)$ such that
\begin{equation*}
 |S\setminus V(M)|\le\gamma|S|\quad(S\in\mathcal S),\qquad
 g(M)\in(1\pm\gamma)W_g\quad(g\in\mathcal F),
\end{equation*}
where $g(M):=\sum_{h\in M}g(h)$.
\end{lemma}

The proof is given in Appendix~\ref{app:proof:lem-new-weighted-resource-matching}.

\endgroup

\section{Regular lower-bound examples}\label{sec:lower-bounds}

Recall that
\begin{equation*}
 \tau_r=\begin{cases}
  2/3,&r=4,\\
  1/2,&r\ge6\text{ even},\\
  1/2+1/(2r-2),&r\ge3\text{ odd}.
 \end{cases}
\end{equation*}
Barber, K\"uhn, Lo and Osthus~\cite[Propositions~12.1 and~12.2]{BKLO2016} showed that $\delta_{C_r}\ge\tau_r$ for every $r\ge3$. We realize the same lower bounds by regular graphs of even degree whose order is a multiple of $r$, obtained by modifying their constructions (for odd $r$, their examples already have these properties). Such graphs also give lower bounds for the resolvable threshold $\delta^{\rm res}_{C_r}$. Our examples do not depend on the decomposition theorems in this paper.

\begin{proposition}
\label{prop:four:lower}
Let $r\ge3$ be an integer. Then
$\delta_{C_r}\ge\tau_r$ and $\delta^{\rm res}_{C_r}\ge\tau_r$.
\end{proposition}
\begin{proof}
We construct regular graphs of even degree and arbitrarily large order
divisible by $r$, with degree-to-order ratio tending to
$\tau_r$ from below, and with no $C_r$-decomposition.
Such graphs are $C_r$-divisible since their edge count is
the product of their order and half their degree.
Hence, for every $d<\tau_r$, there are such graphs of arbitrarily large order with
minimum degree at least $d$ times their order. So $d$ lies in neither of the sets whose
infima define $\delta_{C_r}$ and $\delta^{\rm res}_{C_r}$, and both thresholds are at
least $\tau_r$.

Suppose first that $r$ is odd. We take two parts of size $t$,
where $t$ tends to infinity through multiples of $2r$.
Include all edges between the parts and an even $q$-regular
graph inside each part, where $q$ is the largest nonnegative
even integer strictly less than $t/(r-1)$.
Such internal graphs exist: label each part by the residues
modulo $t$ and join differences
$\pm1,\ldots,\pm q/2$. The resulting graph is
$(t+q)$-regular on $2t$ vertices. Every odd cycle uses at
least one edge inside a part. A decomposition would therefore
require at least $t(t+q)/r$ internal edges, whereas only
$tq$ are available. The inequality $q<t/(r-1)$ makes this
impossible. The degree ratio tends to
$\frac12+\frac1{2r-2}$.

For even $r\ge6$, let $t$ tend to infinity through multiples
of $2r$. On disjoint sets of orders $t-1,t+1$, take a clique
on the first and a clique minus a Hamilton cycle on the
second. Their disjoint union is $(t-2)$-regular on $2t$
vertices. The first component has edge count
$(t-1)(t-2)/2$, which is congruent to $1$ modulo $r$
because $2r\mid t$. Thus the first component has no $C_r$-decomposition,
so neither does the disjoint union. The ratio of the union's degree to
its order is $(t-2)/(2t)\to1/2$.

For $r=4$, take $t\equiv3\pmod4$, tending to infinity.
Let $A,C$ have size $t$ and let $B$ have size $t-1$.
Initially include the cliques on $A,C$ and all edges
between $B$ and $A\cup C$. Delete two disjoint edges
inside $C$. Also delete a bipartite graph between $B$
and $A\cup C$ with degrees four on $B$, two on every
vertex of $A$, one on the four endpoints of the deleted
edges in $C$, and two on the other vertices of $C$.
To obtain it, list the vertices of $A\cup C$, each as often as its prescribed degree
and with the copies of each vertex consecutive, as $x_0,\ldots,x_{4(t-1)-1}$, since
$2t+2(t-4)+4=4(t-1)$. Write $B=\{b_0,\ldots,b_{t-2}\}$ and join $x_j$ to
$b_{j\bmod(t-1)}$. As the copies of a vertex are consecutive and $t-1\ge2$, no two of
them are joined to the same $b_i$. So this bipartite graph is simple, each $b_i$ has
degree four, and each listed vertex has its prescribed degree.

After these deletions, the resulting graph $G$ is $(2t-4)$-regular.
The order $3t-1$ is divisible by four, and the degree
ratio tends to $2/3$. Every $4$-cycle uses an even
number of edges inside $A$. Indeed, a cycle
contained in $A$ uses four such edges. A cycle meeting
both $A$ and its complement can leave $A$ only through
$B$, and, in four steps, uses either zero or two edges
inside $A$. There are no edges from $A$ to $C$ or
inside $B$. However,
$e(G[A])=\binom t2$ is odd for $t\equiv3\pmod4$.
Thus a $4$-cycle decomposition is impossible.
\end{proof}

\section{Reduction to preparation and a regular partition}
\label{sec:main:reduction}
After embedding the factors in the small classes, we apply
Proposition~\ref{prop:family:ordinary-preparation} to each remaining ordinary class
and Proposition~\ref{prop:family:long-preparation} to the long class, if it remains.
Before any edge is assigned, the applicable proposition supplies a vertex set $I$,
the~\emph{inner set} of the class. We then assign each unused edge independently at
random to one of these classes, and write $S^0$ for the spanning subgraph formed by the edges assigned to one such class.
With the probability guaranteed by the applicable proposition, there is a bounded
set of protected edges of $S^0$ with the following property. Every spanning subgraph $S$ of the graph of unused
edges that is regular of the prescribed degree admits an edge-decomposition
into the factors of this class if $S$ contains the protected edges,
$S[I]=S^0[I]$, and
$\Delta(S\triangle S^0)$ is sufficiently small relative to $n$.
Lemma~\ref{lem:family:partition} gives an event of high probability on which, for every choice of a set of edges of $S^0$ for each class with bounded total size, such as the sets of protected edges, there is a regular partition that puts each chosen set into its class, keeps the graph of each class close to its $S^0$, and preserves the sampled graph of each class on every inner set. We state these three results and
Lemma~\ref{lem:family:single-copy} before proving Theorem~\ref{thm:family:fixed-set}. Their proofs appear in
Part~\ref{part:main-proof}.
\begin{proposition}[Ordinary preparation]
\label{prop:family:ordinary-preparation}
Let $\vartheta\in[1/2,1)$, $\alpha_0,\epsilon_{\max}>0$,
$0<\varrho_*,\beta\le1$, and let $r_*\ge3$ be an integer.
There is $\xi>0$ such that, for every $\chi\in(0,1)$, there
are integers $B_{\rm abs},n_0\ge1$ with the following property.

Let $P$ be a simple $D$-regular graph on $V$, where $|V|=n\ge n_0$ and
$D\ge(\vartheta+\alpha_0)n$.
Let $U$ be disjoint from $V$, with $\varrho:=2|U|/D\in[\varrho_*,1]$.
For each $w\in U$, let $F_w$ be an $n$-vertex $2$-factor whose
component lengths $r$ satisfy $\delta_{C_r}\le\vartheta$, and suppose
\begingroup\displaywidowpenalty=10000
\begin{equation*}
 r_*|\{C\in\operatorname{Comp}(F_w):|C|=r_*\}|\ge\beta n
 \qquad(w\in U).
\end{equation*}\endgroup

Then there exists $I\subseteq V$, $|I|\le\epsilon_{\max}n$, such that the
following holds. Let $S^0$ be obtained by retaining each edge of $P$
independently with probability $\varrho$.
With probability at least $1-\chi-n^{-10}$, there is
$A\subseteq E(S^0)$, $|A|\le B_{\rm abs}$, such that every
$2|U|$-regular spanning subgraph $S$ of $P$ satisfying
\begin{equation*}
 \Delta(S\triangle S^0)\le\xi n,\qquad
 S[I]=S^0[I],\qquad A\subseteq E(S)
\end{equation*}
has an edge-decomposition $(F'_w)_{w\in U}$ with $F'_w\cong F_w$.
\end{proposition}

\begin{proposition}[Long-cycle preparation]
\label{prop:family:long-preparation}
Let $\vartheta\in[1/2,1)$, $\alpha_0,\epsilon_{\max}>0$ and
$0<\varrho_*\le1$. There are an integer $L_{\rm cut}\ge3$ and $\xi>0$
such that, for every $\chi\in(0,1)$, there are integers
$B_{\rm abs},n_0\ge1$ with the following property.

Let $P$ be a simple $D$-regular graph on $V$, where $|V|=n\ge n_0$ and
$D\ge(\vartheta+\alpha_0)n$.
Let $U$ be disjoint from $V$, with $\varrho:=2|U|/D\in[\varrho_*,1]$.
For each $w\in U$, let $F_w$ be an $n$-vertex $2$-factor whose
component lengths $r$ satisfy $\delta_{C_r}\le\vartheta$, and suppose
\begingroup\displaywidowpenalty=10000
\begin{equation*}
 \sum_{C\in\operatorname{Comp}(F_w):|C|>L_{\rm cut}}|C|\ge n/2
 \qquad(w\in U).
\end{equation*}\endgroup

Then there exists $I\subseteq V$, $|I|\le\epsilon_{\max}n$, such that the
following holds. Let $S^0$ be obtained by retaining each edge of $P$
independently with probability $\varrho$.
With probability at least $1-\chi-n^{-10}$, there is
$A\subseteq E(S^0)$, $|A|\le B_{\rm abs}$, such that every
$2|U|$-regular spanning subgraph $S$ of $P$ satisfying
\begin{equation*}
 \Delta(S\triangle S^0)\le\xi n,\qquad
 S[I]=S^0[I],\qquad A\subseteq E(S)
\end{equation*}
has an edge-decomposition $(F'_w)_{w\in U}$ with $F'_w\cong F_w$.
\end{proposition}

\begin{lemma}
\label{lem:family:single-copy}
Let $\vartheta\in[1/2,1)$ and $\alpha>0$. There is $n_0=n_0(\vartheta,\alpha)$
such that the following holds for every $n\ge n_0$. Let $G$
be a simple $D$-regular graph on $n$ vertices, where $D$ is
even and $D\ge(\vartheta+\alpha)n$. Let $F$ be an
$n$-vertex $2$-factor such that every component length $r$
of $F$ satisfies $\delta_{C_r}\le\vartheta$. Then there is a spanning subgraph $F'\subseteq G$ with $F'\cong F$.
\end{lemma}

\begin{lemma}
\label{lem:family:partition}
Let $\alpha>0$, let $k$ be a positive integer, and let
$\underline\varrho_a,\xi_a>0$ for $1\le a\le k$. Let $\epsilon_\Sigma:=\alpha/10^5$. Let $B_0\in\mathbb Z_{\ge0}$
be fixed. There is
$n_0=n_0(\alpha,k,(\underline\varrho_a)_a,(\xi_a)_a,B_0)$
such that the following holds for every $n\ge n_0$.

Let $P$ be a $D$-regular simple $n$-vertex graph,
where $D$ is even and $D\ge(1/2+\alpha)n$. Let $m_a$ be positive integers,
with $\sum_a m_a=D/2$ and $\varrho_a:=2m_a/D\ge\underline\varrho_a$.

Let $I^{(a)}\subseteq V(P)$ be fixed sets with $\sum_a|I^{(a)}|\le\epsilon_\Sigma n$.
Let $(S_a^0)_{a\in[k]}$ be the random spanning subgraphs obtained by
assigning each edge of $P$ independently to class $a$ with probability $\varrho_a$.

With probability at least $1-n^{-10}$, the following holds for every subsequently
specified family $A_a\subseteq E(S_a^0)$ with $\sum_a|A_a|\le B_0$. There is a partition
$E(P)=\dot\bigcup_a E(S_a)$ such that
\begin{equation}
\begin{gathered}
 d_{S_a}(v)=2m_a\quad(a\in[k],\ v\in V(P)),\\
 \Delta(S_a\triangle S_a^0)\le\xi_an,\qquad A_a\subseteq E(S_a)
          \quad(a\in[k]),\\
 S_a[I^{(b)}]=S_a^0[I^{(b)}]\quad(a,b\in[k]).
\end{gathered}
\label{eq:family:partition-classes}
\end{equation}

\end{lemma}
The proof is given in Section~\ref{sec:family:partition}.

\section{Decomposition into prescribed factors}
\label{sec:family:conclusion}

We classify the prescribed factors according to whether many vertices
lie in cycles of a common bounded length or in long cycles, and remove
the factors in small classes before partitioning the rest of $G$. This classification follows Keevash and Staden~\cite[Section~9.1]{KeevashStaden2022}.
Lemma~\ref{lem:family:single-copy} supplies the copies for the small
classes, and Lemma~\ref{lem:family:partition} partitions the rest of $G$
into regular graphs for the other classes.

We first allow the order threshold to depend on the set of cycle
lengths, and then deduce the uniform statement of
Theorem~\ref{thm:new:prescribed-factor}.

\begin{theorem}
\label{thm:family:fixed-set}
Let $\mathcal S\subseteq\{3,4,\ldots\}$ be nonempty and
let $\alpha>0$. There exists $n_0=n_0(\mathcal S,\alpha)$
such that the following holds for every $n\ge n_0$.
Let $D$ be an even integer with
$D\ge(\delta_{\mathcal S}+\alpha)n$, and let $G$ be an
$n$-vertex $D$-regular graph. For every list
$F_1,\ldots,F_{D/2}$ of $n$-vertex $2$-regular graphs
whose component lengths belong to $\mathcal S$, the graph
$G$ has an edge-decomposition into $F_1,\ldots,F_{D/2}$.
\end{theorem}

\begin{proof}[Proof of Theorem~\ref{thm:family:fixed-set}]
Fix $\mathcal S$ and $\alpha>0$, and set $\vartheta:=\delta_{\mathcal S}$.
Proposition~\ref{prop:four:lower} gives $\delta_{C_r}\ge1/2$ for every
$r\ge3$, so $\vartheta\ge1/2$. We may assume $\vartheta+\alpha<1$,
since otherwise no simple graph satisfies the degree hypothesis.
Set $\kappa_L:=\alpha/1000$ and $\epsilon_\Sigma:=\alpha/(2\cdot10^5)$, which is the
constant $\epsilon_\Sigma$ of Lemma~\ref{lem:family:partition} with $\alpha/2$ playing
the role of $\alpha$. Let $L_{\rm cut}$ and $\xi_L$ be the constants $L_{\rm cut}$ and
$\xi$ given by Proposition~\ref{prop:family:long-preparation} when $\alpha/2$, $\kappa_L$ and
$\epsilon_\Sigma/4$ play the roles of $\alpha_0$, $\varrho_*$ and $\epsilon_{\max}$.
Set $\kappa_S:=\alpha/(1000L_{\rm cut})$ and $\chi:=1/(100(L_{\rm cut}+2))$. For every
integer $3\le r\le L_{\rm cut}$ with $\delta_{C_r}\le\vartheta$, let $\xi_r$ be the
constant $\xi$ of Proposition~\ref{prop:family:ordinary-preparation} with $r$,
$1/(2L_{\rm cut})$, $\alpha/2$, $\kappa_S$ and $\epsilon_\Sigma/(2L_{\rm cut})$ playing
the roles of $r_*$, $\beta$, $\alpha_0$, $\varrho_*$ and $\epsilon_{\max}$.
Let $B_{{\rm abs},L}$ and $B_{{\rm abs},r}$ be the integers $B_{\rm abs}$ that these
applications of Propositions~\ref{prop:family:long-preparation}
and~\ref{prop:family:ordinary-preparation} give for $\chi$, and set
$B_0:=B_{{\rm abs},L}+\sum_rB_{{\rm abs},r}$, summing over these $r$.
All these constants depend only on $\mathcal S$ and $\alpha$. Let $n_0(\mathcal S,\alpha)$
be the maximum of $2(L_{\rm cut}+2)$ and the order thresholds of
Lemma~\ref{lem:family:single-copy} with $\alpha/2$ playing the role of $\alpha$, of these
applications of Propositions~\ref{prop:family:ordinary-preparation}
and~\ref{prop:family:long-preparation} for $\chi$, and of
Lemma~\ref{lem:family:partition} with $\alpha/2$, $\kappa_S$ and $B_0$ playing the roles of
$\alpha$, every $\underline\varrho_a$ and $B_0$ and with each nonempty subfamily of
$\xi_L$ and the $\xi_r$ and its size playing the roles of $(\xi_a)_{a\in[k]}$ and $k$.

Let $n\ge n_0(\mathcal S,\alpha)$, and let $D$, $G$ and $F_1,\ldots,F_{D/2}$ be as in
the theorem. We place a prescribed factor in the long class if at least
$n/2$ of its vertices belong to cycles longer than $L_{\rm cut}$.
Every other factor has at least $n/2$ vertices in cycles of length
at most $L_{\rm cut}$, so for some $r\le L_{\rm cut}$ its
$r$-cycle components cover at least $n/(2L_{\rm cut})$ vertices.
We assign the factor to the ordinary class indexed by the least such $r$,
which lies in $\mathcal S$ and so satisfies $\delta_{C_r}\le\vartheta$.
We write $\xi_a:=\xi_L$ and $B_{{\rm abs},a}:=B_{{\rm abs},L}$ if $a$ is the long
class, and $\xi_a:=\xi_r$ and $B_{{\rm abs},a}:=B_{{\rm abs},r}$ if $a$ is the ordinary
class indexed by $r$.
The long class is called small if it contains fewer than $\kappa_Ln$
prescribed factors, and an ordinary class is called small if it contains
fewer than $\kappa_Sn$. There are at most $L_{\rm cut}$ ordinary classes.
Thus the total number $h$ of prescribed factors in small classes satisfies
$h<(\kappa_L+L_{\rm cut}\kappa_S)n=\alpha n/500$.
We remove copies of these $h$ factors successively, using
Lemma~\ref{lem:family:single-copy} with $\alpha/2$ playing the role of $\alpha$.
After $j\le h$ removals, the remaining graph is $(D-2j)$-regular with
even degree at least $(\vartheta+\alpha/2)n$. If $j<h$, every component
length $r$ of the next factor belongs to $\mathcal S$, so $\delta_{C_r}\le\vartheta$.

Let $P$ be the graph left after these removals, and set $D_0:=D-2h$.
For each remaining class $a$, let $m_a$ be its number of prescribed
factors and set $\varrho_a:=2m_a/D_0$.
Since $\sum_a m_a=D_0/2$, we have $\sum_a\varrho_a=1$.
The long class, if it remains, has $\varrho_a\ge2\kappa_L$, and each
remaining ordinary class has $\varrho_a\ge2\kappa_S$, because $D_0<n$.
For each remaining class $a$, the application of
Proposition~\ref{prop:family:ordinary-preparation} or~\ref{prop:family:long-preparation}
that defines $\xi_a$, for $\chi$ and with $P$, $D_0$ and the factors of class $a$,
indexed by a set of size $m_a$ disjoint from $V(P)$, playing the roles of $P$, $D$ and
$(F_w)_{w\in U}$, supplies a set $I^{(a)}\subseteq V(P)$ before sampling. The bounds on
$\epsilon_{\max}$ give $\sum_a|I^{(a)}|\le3\epsilon_\Sigma n/4\le\epsilon_\Sigma n$.
We assign each edge of $P$ independently to one class, to class $a$ with probability
$\varrho_a$, and let $S_a^0$ be the spanning subgraph of $P$ formed by the edges assigned
to $a$. Then $S_a^0$ has the law of $S^0$ in this application.

Let $\mathcal G_a$ be the event that there is a set
$A_a\subseteq E(S_a^0)$ with $|A_a|\le B_{{\rm abs},a}$ such that
every $2m_a$-regular spanning subgraph $S\subseteq P$ satisfying
\begin{equation*}
 \Delta(S\triangle S_a^0)\le\xi_a n,\qquad
 S[I^{(a)}]=S_a^0[I^{(a)}],\qquad A_a\subseteq E(S)
\end{equation*}
has an edge-decomposition into the prescribed factors assigned to class $a$.
This application, with $I^{(a)}$, $S_a^0$ and $A_a$ playing the roles of $I$, $S^0$ and $A$,
gives $\Pr(\mathcal G_a)\ge1-\chi-n^{-10}$.
We apply Lemma~\ref{lem:family:partition} to $P$ and the $m_a$, $I^{(a)}$ and $\xi_a$ of the
remaining classes, with $\alpha/2$, $D_0$, the number of remaining classes and $\kappa_S$
playing the roles of $\alpha$, $D$, $k$ and every $\underline\varrho_a$. Its degree
hypothesis follows from $D_0\ge(\vartheta+\alpha/2)n$ and $\vartheta\ge1/2$, and
$\varrho_a\ge\kappa_S$ holds as $\kappa_S<\kappa_L$.
Let $\mathcal E_{\rm part}$ be the event that its conclusion holds
for every family $A_a\subseteq E(S_a^0)$ with $\sum_a|A_a|\le B_0$.
The lemma gives $\Pr(\mathcal E_{\rm part})\ge1-n^{-10}$.
Since there are at most $L_{\rm cut}+1$ remaining classes and
$n\ge2(L_{\rm cut}+2)$, the union bound gives
$\Pr(\mathcal E_{\rm part}\cap\bigcap_a\mathcal G_a)
\ge1-(L_{\rm cut}+1)\chi-(L_{\rm cut}+2)n^{-10}>0$.

Fix an outcome in this intersection, and choose the sets $A_a$
provided by the events $\mathcal G_a$. As
$\sum_a|A_a|\le\sum_aB_{{\rm abs},a}\le B_0$, the event $\mathcal E_{\rm part}$ gives a
partition $E(P)=\dot\bigcup_a E(S_a)$ satisfying~\eqref{eq:family:partition-classes}
for these sets. By~\eqref{eq:family:partition-classes} with $b=a$, each $S_a$
satisfies the conditions in the definition of $\mathcal G_a$ and so decomposes into
the factors of class $a$. Together with the $h$ removed copies, these decompositions
partition $E(G)$ into the full prescribed list.
\end{proof}

\begin{proof}[Proof of Theorem~\ref{thm:new:prescribed-factor}]
Fix $\alpha>0$, and let $\Theta_\alpha$ be the finite set of reals of the form
$1/2+j\alpha/2$ with $j\ge0$ an integer that are less than $1$. For
$\theta\in\Theta_\alpha$, let
\begin{equation*}
 \mathcal S_\theta:=\{r\ge3:\delta_{C_r}\le\theta\},
\end{equation*}
so that $\delta_{\mathcal S_\theta}\le\theta$ whenever $\mathcal S_\theta\ne\varnothing$.
For each $\theta\in\Theta_\alpha$ with $\mathcal S_\theta\ne\varnothing$, apply
Theorem~\ref{thm:family:fixed-set} to $\mathcal S_\theta$ with $\alpha/2$ playing the
role of $\alpha$, and denote its order threshold by $n_\theta$. Let $n_0(\alpha)$ be
the maximum of $1$ and these $n_\theta$. As $\Theta_\alpha$ is finite, $n_0(\alpha)$
depends only on $\alpha$.

Now let $\mathcal S\subseteq\{3,4,\ldots\}$ be nonempty, let $n\ge n_0(\alpha)$, and
let $D$, $F_1,\ldots,F_{D/2}$ and $G$ be as in the theorem. As $G$ is simple, $D<n$,
so $\delta_{\mathcal S}+\alpha<1$. Proposition~\ref{prop:four:lower} gives
$\delta_{C_r}\ge1/2$ for every $r\ge3$, so $\delta_{\mathcal S}\ge1/2$. Let $\theta$ be
the least real of the form $1/2+j\alpha/2$ with $j\ge0$ an integer such that
$\theta\ge\delta_{\mathcal S}$. Then $\theta<\delta_{\mathcal S}+\alpha/2<1$, so
$\theta\in\Theta_\alpha$. Every $r\in\mathcal S$ satisfies
$\delta_{C_r}\le\delta_{\mathcal S}\le\theta$, so $\mathcal S\subseteq\mathcal S_\theta$.
In particular, $\mathcal S_\theta\ne\varnothing$ and $n\ge n_\theta$. Moreover,
\begin{equation*}
 D\ge(\delta_{\mathcal S}+\alpha)n>(\theta+\alpha/2)n
 \ge(\delta_{\mathcal S_\theta}+\alpha/2)n.
\end{equation*}
Every prescribed factor has all its cycle lengths in
$\mathcal S\subseteq\mathcal S_\theta$. Theorem~\ref{thm:family:fixed-set}, applied to
$\mathcal S_\theta$ with $\alpha/2$ playing the role of $\alpha$, therefore decomposes
$G$ into $F_1,\ldots,F_{D/2}$.
\end{proof}

The identity $\delta_{C_r}=\tau_r$ gives, for every odd $L\ge3$
and every integer $r\ge L$,
\begin{equation}
 \delta_{C_r}\le\delta_{C_L} = \tau_L =  1/2 + 1/(2L-2).
 \label{eq:threshold:monotonicity}
\end{equation}

\begin{proof}[Proof of Corollary~\ref{cor:new:factor-consequences}]
Fix $\alpha>0$, take $n_0(\alpha)$ from
Theorem~\ref{thm:new:prescribed-factor}, and let $L\ge3$ be odd.
For (i), let $\mathcal S_1:=\{L,L+1,\ldots\}$.
By~\eqref{eq:threshold:monotonicity} and $L\in\mathcal S_1$,
$\delta_{\mathcal S_1}=\delta_{C_L}=1/2+1/(2L-2)$.

For (ii), let $\mathcal S_2:=\{4,5,6,\ldots\}$.
By~\eqref{eq:threshold:monotonicity} with $5$ playing the role of $L$, every
$r\ge5$ satisfies $\delta_{C_r}\le\tau_5=5/8$. As $\delta_{C_4}=2/3$~\cite{BKLO2016},
this gives $\delta_{\mathcal S_2}=2/3$.
For (iii), let $\mathcal S_3:=\{6,8,10,\ldots\}$. As $\delta_{C_r}=1/2$ for every
even $r\ge6$~\cite{BKLO2016}, we have $\delta_{\mathcal S_3}=1/2$.

For each $i\in\{1,2,3\}$, apply
Theorem~\ref{thm:new:prescribed-factor} with $\mathcal S_i$ playing the role of
$\mathcal S$ and with $F$ playing the role of each of $F_1,\ldots,F_{D/2}$.
In case (i), (ii), or (iii), the cycles of $F$ have lengths
in the corresponding set, and the stated degree bound is exactly
$D\ge(\delta_{\mathcal S_i}+\alpha)n$.
The same threshold $n_0(\alpha)$ works for all three choices
of the allowed set, independently of $L$.
\end{proof}

\begin{proof}[Proof of Corollary~\ref{cor:resolvable_threshold}]
Fix $r\ge3$ and $\alpha>0$, and apply
Theorem~\ref{thm:new:prescribed-factor} with $\{r\}$ playing the role of $\mathcal S$. Then
$\delta_{\{r\}}=\delta_{C_r}$. For $r\mid n$, let each of the
$D/2$ prescribed factors be a union of $n/r$ disjoint $r$-cycles. Every sufficiently large regular graph
whose degree is even and at least $(\delta_{C_r}+\alpha)n$ has a decomposition
into these factors. Since $\alpha$ was arbitrary, this gives
$\delta^{\rm res}_{C_r}\le\delta_{C_r}$.
The lower bound $\delta^{\rm res}_{C_r}\ge\tau_r$ is
Proposition~\ref{prop:four:lower}, whose examples have even degree
and order divisible by $r$. Since $\delta_{C_r}=\tau_r$ by
Section~\ref{subsec:cycle_decomp}, the two bounds coincide.
\end{proof}

\part{Fractional weights and approximate decompositions}
\label{part:common-tools}

This part supplies the weights behind the approximate packings of the
proof: the first stage
(Section~\ref{sec:overview:most-complement} and Part~\ref{part:main-proof}) and
part~(3) of each cover-down
step (Section~\ref{sec:overview:completion} and Part~\ref{part:completion}).
It also defines the interval samples and the random completion subgraphs,
provides tools for
estimating them, and
gives the load corrections used in the cover-down steps. Part~\ref{part:covering-absorbers} supplies the local
coverings for these steps and the wheel absorbers for the terminal
remainder.

Keevash and Staden~\cite[Sections~6 and~7]{KeevashStaden2022} use typicality
and estimates for the sampled rim arcs and spokes to give all wheels of the
same kind at a given hub the same weight. Under a minimum degree condition,
even the number of cycles of a fixed length through an edge can vary
substantially from edge to edge. We therefore build our
weights from fractional decompositions and, in the cover-down steps, correct
their loads to exactly one.
\begin{itemize}
\item \emph{Cycle weights.}
Section~\ref{sec:four:bounded-cycle-weights} obtains fractional
$C_\ell$-decompositions with weights bounded above and below from a theorem of
Delcourt, Henderson, Lesgourgues and
Postle~\cite[Theorem~2.12]{DelcourtHendersonLesgourguesPostle2025}. These are
lifted to weights on unmarked wheels (Section~\ref{sec:writing:factor-overview})
and on ordinary wheels. Marked wheels encode
paths, so they need weights on closed walks that visit the vertex classes of a
subgraph of a blow-up of a cycle once each, in cyclic order.
Section~\ref{sec:writing:cyclic-fractional} shows how to join weighted paths
through consecutive blocks of vertex classes into weighted cycles, and
Section~\ref{sec:four:prescribed-loads} combines this with the rapid mixing
argument of Joos and K\"uhn~\cite[Section~3]{JK2022} and Brouwer's
fixed-point theorem (Theorem~\ref{thm:prelim:brouwer}) to prescribe the edge loads exactly
(Theorem~\ref{thm:four:long-capacities}).
Section~\ref{sec:four:successor-weights} applies this theorem to obtain the
initial weights for the successor encoding. In the rim digraph left after
sampling and edge deletion, Section~\ref{sec:marked_cycle_weights} combines
Theorem~\ref{thm:four:long-capacities} with a hyperplane separation argument to obtain marked cycle weights whose
arc loads are prescribed values close to one.
\item \emph{Samples and estimates.}
Section~\ref{sec:four:local-intervals} records two elementary tools for
common neighborhoods and cuts and defines the interval samples.
Section~\ref{sec:four:completion-samples} defines the random completion subgraphs,
whose sampling estimates are proved in
Sections~\ref{subsec:completion:reference-estimates} and~\ref{sec:completion:proof}.
Section~\ref{sec:four:subgraph-estimates} bounds how weighted subgraph counts
change when edges are altered or when one sampled input changes, and, for any
two distinct physical edges, bounds the total weight of the candidate wheels
containing both.
\item \emph{Exact loads.} Section~\ref{sec:four:relative-weights} corrects
ordinary wheel weights so that every rim edge and spoke has load exactly one.
Section~\ref{sec:four:marked-wheel-weights} does the same for marked wheels,
using the alternating $4$-cycle corrections of
Section~\ref{sec:four:signed-corrections}.
Section~\ref{sec:four:divisibility-correction} deletes a sparse subgraph so
that the marked degree identities~\eqref{eq:marked:exact-degrees} hold exactly, and
Section~\ref{sec:four:approximate-packings} combines these results into
approximate wheel packings.
\end{itemize}

\section{Fractional cycle decompositions with bounded positive weights}
\label{sec:four:bounded-cycle-weights}

For the initial weights on unmarked wheels (Section~\ref{sec:writing:factor-overview})
and ordinary wheels, we need fractional
$C_\ell$-decompositions with comparable positive weights on all copies of
$C_\ell$. We obtain these in Theorem~\ref{thm:four:dense-spread} by applying
a result of Delcourt, Henderson, Lesgourgues and
Postle~\cite[Theorem~2.12]{DelcourtHendersonLesgourguesPostle2025}. We first
define the fractional threshold in their degree hypothesis.

For\phantomsection\label{gls:fractional-cycle-decomposition-threshold} an
integer $r\ge3$, let $\delta_{C_r}^*$ be the infimum of $d\in[0,1]$ such that,
for every $\varepsilon>0$, every sufficiently large graph $G$ with
$\delta(G)\ge(d+\varepsilon)|V(G)|$ has a fractional $C_r$-decomposition.

Theorem~\ref{thm:four:dense-spread} uses the inequality
$\delta_{C_r}^*\le\delta_{C_r}$ for graphs that need not be
$C_r$-divisible. This inequality is not immediate, because $\delta_{C_r}$
concerns only $C_r$-divisible graphs (Section~\ref{subsec:cycle_decomp}),
whereas the definition of $\delta_{C_r}^*$ has no divisibility condition. We
prove it in Appendix~\ref{app:proof:thm-four-cycle-fractional-threshold}.

\begin{theorem}
\label{thm:four:cycle-fractional-threshold}
For every integer $r\ge3$, we have $\delta_{C_r}^*\le\delta_{C_r}$.
\end{theorem}

\begin{theorem}
\label{thm:four:dense-spread}
Let $\ell\ge3$ be an integer, and let $\alpha>0$.
There exist $B_{\lambda}>1$ and $n_0$, depending only on $\ell,\alpha$,
such that the following holds for every $n\ge n_0$.
Let $G$ be an $n$-vertex graph with $\delta(G)\ge(\delta_{C_\ell}+\alpha)n$.
Then there is a fractional $C_\ell$-decomposition $\omega$ of $G$ with
$B_{\lambda}^{-1}n^{2-\ell}\le\omega(C')\le B_{\lambda}n^{2-\ell}$ for all
$C' \in \mathcal{C}_\ell(G)$.
\end{theorem}
\begin{proof}
We may assume $\alpha<1/2$, as $\delta_{C_\ell}\ge1/2$
(Proposition~\ref{prop:four:lower}) and $\delta(G)<n$.
By Theorem~\ref{thm:four:cycle-fractional-threshold},
$\delta(G)\ge(\delta^*_{C_\ell}+\alpha)n$. The result of Delcourt,
Henderson, Lesgourgues and
Postle~\cite[Theorem~2.12]{DelcourtHendersonLesgourguesPostle2025}, with
$C_\ell$ and $\alpha$ playing the roles of $F$ and $\varepsilon$, gives
constants $\sigma\in(0,1)$ and $C_0\ge1$ such that for all sufficiently large
$n$ every $n$-vertex graph $G$ with minimum degree at least
$(\delta^*_{C_\ell}+\alpha)n$ has a fractional $C_\ell$-decomposition
$\omega$ with
\begin{equation*}
 \frac{\sigma}{\binom{n-2}{\ell-2}}
 \le \omega(C')
 \le \frac{C_0}{\binom{n-2}{\ell-2}}
\end{equation*}
for all $C'\in\mathcal C_\ell(G)$. Their fractional decomposition threshold
for $C_\ell$ is $\delta^*_{C_\ell}$. We take $n_0\ge2\ell$ at least the order
required there, and set $B_{\lambda}:=2^\ell\ell!\,C_0/\sigma$. For $n\ge2\ell$,
we have $(n/2)^{\ell-2}/(\ell-2)!\le\binom{n-2}{\ell-2}\le n^{\ell-2}/(\ell-2)!$,
which gives the stated bounds.
\end{proof}

\section{Path weightings and endpoint matrices}
\label{sec:writing:cyclic-fractional}

The proof of Theorem~\ref{thm:four:long-capacities} builds cycle weightings
in subgraphs of blow-ups of cycles from path weightings on consecutive blocks
of vertex classes. This section provides its tools.
Suppose that we can weight the tuples with one vertex in each class shared
by consecutive blocks so that the total weight on each pair of consecutive
vertices equals the corresponding entry of the endpoint matrix of the block
between them.
Lemma~\ref{doLpart:lem:conditional-realization} then joins the paths into
cycles so that the cycles using a given path in its block have total weight
equal to the weight of that path. For an open chain of blocks whose matrices
have matching positive marginals at the shared classes,
\eqref{doLpart:eq:chain-joint} gives a joint weighting with the specified
consecutive pair marginals, and its end marginal is obtained by
iterating~\eqref{doLpart:eq:composition}. To close the cycle, the proof of
Theorem~\ref{thm:four:long-capacities} uses Brouwer's fixed-point theorem (Theorem~\ref{thm:prelim:brouwer})
to choose the matrices so that the transpose of this end marginal equals the
endpoint matrix of the remaining block.

\paragraph{Cyclic-partite graphs.}
For\phantomsection\label{gls:cyclic-partite-graph-and-interface} an integer
$\ell\ge3$, an \emph{$\ell$-cyclic graph} is a finite simple graph $G$ with a
specified partition
$V(G)=V_0\mathbin{\dot\cup}\cdots\mathbin{\dot\cup}V_{\ell-1}$ such that every
edge joins $V_i$ to $V_{i+1}$ for some $i$, with indices modulo $\ell$.
We also call an $\ell$-cyclic graph a \emph{cyclic-partite graph}.
A\phantomsection\label{gls:part-respecting-cycles} \emph{part-respecting $C_\ell$} is a cycle
$(v_0,\ldots,v_{\ell-1})$ with $v_i\in V_i$ and
$v_iv_{i+1}\in E(G)$ for every $i$.

The following theorem is used in the proof of Theorem~\ref{thm:four:long-capacities}.

\begin{theorem}[Brouwer's fixed-point theorem~\cite{Brouwer1911}]\label{thm:prelim:brouwer}
Let $E$ be a finite-dimensional real vector space,
let $K\subseteq E$ be nonempty, compact and convex, and let $T:K\to K$ be continuous.
Then there is $x\in K$ with $T(x)=x$.
\end{theorem}

\paragraph{Path weightings.}
Let\phantomsection\label{gls:path-weighting-edge-load-and-endpoint-matrix}
$q\ge1$ be an integer, let $G$ be a graph, let $Z_0,\ldots,Z_q$ be disjoint
finite subsets of $V(G)$, and let $\mathcal P$ be a set of paths
$(v_0,\ldots,v_q)$ in $G$ with $v_j\in Z_j$ for every $0\le j\le q$.
A \phantomsection\label{gls:path-weighting-edge-load-and-endpoint-matrix:weighting}%
\emph{path weighting} is a function $\lambda:\mathcal P\to\mathbb R_{\ge0}$.
Its \emph{total mass} is $\sum_{P\in\mathcal P}\lambda(P)$.
Its\phantomsection\label{gls:path-weighting-edge-load-and-endpoint-matrix:edge-load}
\emph{load} on a pair $(v,w)\in Z_{j-1}\times Z_j$, where $1\le j\le q$, is
the total weight of the paths $(v_0,\ldots,v_q)\in\mathcal P$ with
$v_{j-1}=v$ and $v_j=w$.
The\phantomsection\label{gls:path-weighting-edge-load-and-endpoint-matrix:endpoint-matrix}
\emph{endpoint matrix} of $\lambda$ is the nonnegative matrix on
$Z_0\times Z_q$ whose $(x,z)$ entry is the total weight of the paths
$(v_0,\ldots,v_q)\in\mathcal P$ with $v_0=x$ and $v_q=z$.
Its row and column sums are the total weights of the paths starting at each
$x$ and ending at each $z$, respectively.

We\phantomsection\label{gls:path-weighting-edge-load-and-endpoint-matrix:weighted-balance}
also use nonnegative capacities on the pairs of vertices in consecutive
classes. For $1\le j<q$, capacity functions
$a:Z_{j-1}\times Z_j\to[0,\infty)$ and $a':Z_j\times Z_{j+1}\to[0,\infty)$
are \emph{balanced at $Z_j$} if
$\sum_{x\in Z_{j-1}}a(x,y)=\sum_{z\in Z_{j+1}}a'(y,z)$ for every $y\in Z_j$.

\paragraph{Composition of endpoint matrices.}
For finite sets $S,T$, the row and column marginals of a nonnegative
matrix $Q:S\times T\to\mathbb R_{\ge0}$ are
$\sum_{t\in T}Q(s,t)$ and $\sum_{s\in S}Q(s,t)$, respectively.
For\phantomsection\label{gls:composition-of-endpoint-matrices:joint} finite sets $X_1,\ldots,X_k$, a \emph{joint weighting} is a function
$w:\prod_{i=1}^kX_i\to\mathbb R_{\ge0}$.
For $I\subseteq[k]$, its \emph{marginal} on the coordinates in $I$ is the
function on $\prod_{i\in I}X_i$ given by
\begin{equation*}
 (x_i)_{i\in I}\longmapsto
 \sum_{\substack{(y_1,\ldots,y_k)\in\prod_{j=1}^kX_j\\
                  y_i=x_i\ (i\in I)}}w(y_1,\ldots,y_k).
\end{equation*}
Its mass is $\sum_{\mathbf x}w(\mathbf x)$, which need not be one. For a
joint weighting on a product of sets $X_i$, its $(X_i,X_j)$ marginal, for $i\ne j$, is its
marginal on the coordinates $i$ and $j$, read as a matrix on
$X_i\times X_j$.

Let\phantomsection\label{gls:composition-of-endpoint-matrices} $s\ge1$ be an integer
and let $X_0,\ldots,X_s$ be finite sets. Fix $B>0$.
For $0\le i<s$, let $K_i$ be a nonnegative matrix of total mass $B$ on
$X_i\times X_{i+1}$. For each $1\le i<s$, suppose that the column marginal
of $K_{i-1}$ and the row marginal of $K_i$ agree, and write
$m_i:X_i\to(0,\infty)$ for their common marginal, which we assume to be
strictly positive.
For two consecutive matrices, we define
\begin{equation}
\label{doLpart:eq:composition}
 (K_{i-1}\star K_i)(x,z)
 :=
 \sum_{y\in X_i}
 \frac{K_{i-1}(x,y)K_i(y,z)}{m_i(y)}.
\end{equation}
For each $y\in X_i$, the division by $m_i(y)$ gives the concatenations
through $y$ total weight $m_i(y)$. Since
$\sum_zK_i(y,z)=\sum_xK_{i-1}(x,y)=m_i(y)$, the matrix $K_{i-1}\star K_i$
has the same row sums as $K_{i-1}$ and the same column sums as $K_i$.
For the full chain, we define a joint weighting by
\begin{equation}
\label{doLpart:eq:chain-joint}
 J(x_0,\ldots,x_s)
 :=
 \frac{\prod_{i=0}^{s-1}K_i(x_i,x_{i+1})}
 {\prod_{i=1}^{s-1}m_i(x_i)}.
\end{equation}
Summing~\eqref{doLpart:eq:chain-joint} successively over its coordinates shows
that $J$ has total mass $B$, that its $(X_i,X_{i+1})$ marginal is $K_i$, and
that its $(X_0,X_s)$ marginal is the iterated composition
$K_0\star K_1\star\cdots\star K_{s-1}$.

The next lemma converts a joint weighting on the endpoint classes
$X_0,\ldots,X_{k-1}$ into cycle weights. The matrices $K_i$ in its statement
are the endpoint matrices of path weightings.

\begin{lemma}\label{doLpart:lem:conditional-realization}
Let $k\ge2$ be an integer, and let $B>0$.
Let $X_0,\ldots,X_{k-1}$ be disjoint finite sets, indexed modulo $k$.
For every $i$, let $I_i$ be a sequence of vertex classes from $X_i$ to
$X_{i+1}$. All but at most one of these sequences have an internal class.
Suppose the internal classes are pairwise disjoint and disjoint from every $X_j$.
Let $G$ be a graph on these classes. For $I_i=(Z_0,\ldots,Z_q)$, let
$\mathcal P_i$ consist of the paths $(v_0,\ldots,v_q)$ in $G$ with $v_j\in Z_j$
for every $0\le j\le q$.
For $P\in\mathcal P_i$, let $s(P)\in X_i$ and $t(P)\in X_{i+1}$
be its first and last vertices.
Let $\lambda_i:\mathcal P_i\to\mathbb R_{\ge0}$, and let
\begin{equation*}
 K_i(x,z):=\sum_{\substack{P\in\mathcal P_i\\s(P)=x,\ t(P)=z}}\lambda_i(P)
 \qquad(x\in X_i,\ z\in X_{i+1}).
\end{equation*}
Let $J:\prod_{i=0}^{k-1}X_i\to\mathbb R_{\ge0}$ have total mass $B$
and $(X_i,X_{i+1})$ marginal $K_i$ for every $i$.
Let $\mathcal C$ be the family of cycles formed by concatenating one path
from each $\mathcal P_i$ in cyclic class order. For $C\in\mathcal C$,
let $P_i(C)$ be its subpath through the classes of $I_i$.
For $C\in\mathcal C$, let $x_i$ be its vertex in $X_i$ and let
$\mathbf x:=(x_0,\ldots,x_{k-1})$. We define
\begin{equation}
 \omega(C):=
 \begin{cases}
 J(\mathbf x)\displaystyle\prod_{i=0}^{k-1}
       \dfrac{\lambda_i(P_i(C))}{K_i(x_i,x_{i+1})},&J(\mathbf x)>0,\\
 0,&J(\mathbf x)=0.
 \end{cases}
 \label{doLpart:eq:conditional-cycle-weight}
\end{equation}
This weighting is well defined, has total mass $B$, and satisfies
\begin{equation*}
 \sum_{\substack{C\in\mathcal C\\P_i(C)=P}}\omega(C)=\lambda_i(P)
 \quad(i\in\mathbb Z/k\mathbb Z,\ P\in\mathcal P_i).
\end{equation*}
\end{lemma}
\begin{proof}
We first check that $\omega$ is well defined. If $K_i(x,z)>0$, then
$\sum_{P\in\mathcal P_i:\,s(P)=x,\ t(P)=z}\lambda_i(P)/K_i(x,z)=1$.
If $K_i(x,z)=0$, then every path with these endpoints has weight zero, and
$J(\mathbf x)=0$ for every $\mathbf x\in\prod_jX_j$ with $x_i=x$ and
$x_{i+1}=z$, since $K_i$ is a marginal of the nonnegative function $J$.
Thus every denominator used in~\eqref{doLpart:eq:conditional-cycle-weight}
is positive.

Next, paths whose endpoints agree in each $X_i$ concatenate to a simple
cycle, because the vertex classes are disjoint and at most one of the paths
has length one. Each cycle $C$ determines its subpaths $P_i(C)$.

Now fix $i$ and $P\in\mathcal P_i$ with endpoints $(x,z)$.
If $K_i(x,z)>0$, then summing first over the paths in $\mathcal P_j$ for
$j\ne i$ gives
\begin{equation*}
 \sum_{C:\,P_i(C)=P}\omega(C)
 =\frac{\lambda_i(P)}{K_i(x,z)}
   \sum_{\mathbf x:\,x_i=x,\ x_{i+1}=z}J(\mathbf x)
 =\lambda_i(P).
\end{equation*}
If $K_i(x,z)=0$, both sides are zero by the first paragraph.
Finally, summing over $P\in\mathcal P_i$ for any fixed $i$ gives
$\sum_{C\in\mathcal C}\omega(C)=\sum_{x,z}K_i(x,z)=B$, as $K_i$ is a marginal of $J$.
\end{proof}

\section{Fractional decompositions with prescribed edge loads}\label{sec:four:prescribed-loads}

We construct fractional cycle decompositions with prescribed edge loads in
cyclic-partite graphs. In the main proof, this supplies the initial weights
for the successor encoding (Theorem~\ref{thm:four:successor-kernel}) and,
through Theorem~\ref{thm:capacity:marked-numerical}, the marked cycle weights
used to correct the loads on both types of rim arc after sampling. The capacities need not be
uniform, but they must be\phantomsection\label{gls:local-balance-and-cyclic-degree} \emph{locally balanced}: the capacities entering and
leaving each vertex have equal sums. The mixing assumptions may fail at one
transition. Section~\ref{sec:marked_cycle_weights} uses this at the
transition that carries the marked arcs, which are much sparser than the unmarked arcs.

We adapt the rapid mixing argument of Joos and
K\"uhn~\cite[Section~3]{JK2022} to the chain through the classes, allowing one
exceptional transition, and combine it with the endpoint matrices of
Section~\ref{sec:writing:cyclic-fractional}. Joos and K\"uhn instead adjust
approximate cycle weights with transporters~\cite[Section~4]{JK2022}. We
divide the transitions into three blocks, each consisting of sufficiently
many transitions. On each block, mixing lets us prescribe the endpoint matrix
of a first path weighting, subject only to each row and column sum being one
third of the total capacity leaving the corresponding vertex, while this weighting
uses less than half of each positive capacity. A second path weighting has the same
total mass as the first and uses half of the residual capacity on each
pair. By Brouwer's fixed-point theorem (Theorem~\ref{thm:prelim:brouwer}),
we can choose the prescribed matrices so that each is the transpose of the
composition of the endpoint matrices of the second weightings on the other
two blocks, taken in cyclic order.
Lemma~\ref{doLpart:lem:conditional-realization} then gives one cycle
weighting for each block, joining its first weighting with the second
weightings on the other two blocks. Summing the three cycle weightings uses
the first weighting on each block once and the second twice, which gives the
prescribed loads.
Section~\ref{sec:marked_cycle_weights} also uses
Theorem~\ref{thm:four:long-capacities} to give a short proof of the graph
case of~\cite[Theorem~1.3]{JK2022}.

\begin{theorem}
\label{thm:four:long-capacities}
Let $0<\kappa<1$, $B\ge1$ and $a,d>1$.
Let $t$ be an integer satisfying
\begin{equation*}
 t\ge 1+3\left\lceil \frac{\log(10(B+1))}{-\log(1-\kappa)} \right\rceil .
\end{equation*}

Let $c\ge 12t+4$ be an integer. There exists $B_{\rm cyc}>1$ such that the
following holds for every integer $n\ge1$.

Let $V_0,\ldots,V_{c-1}$ be disjoint sets of size $n$, and let
$a_i:V_i\times V_{i+1}\to\mathbb R_{\ge0}$ be locally balanced
capacity functions. For $i\in\mathbb Z/c\mathbb Z$ and $x\in V_i$, we define
\begin{equation*}
 d_i(x):=\sum_{y\in V_{i+1}}a_i(x,y) =\sum_{z\in V_{i-1}}a_{i-1}(z,x),\qquad M:=\sum_{x\in V_i}d_i(x),
\end{equation*}
where local balance makes $M$ independent of $i$.
Suppose every positive capacity lies in $[1/a,a]$ and
$n/d\le d_i(x)\le dn$. We define $P_i(x,y):=a_i(x,y)/d_i(x)$ and $\mu_i(x):=d_i(x)/M$.

Let $J\subseteq\mathbb Z/c\mathbb Z$ with $|J|\le1$.
Suppose that $P_i(x,y)\le B\mu_{i+1}(y)$ for every
$i\notin J$, $x\in V_i$ and $y\in V_{i+1}$.
For each $i$ with $i,i+1,i+2\notin J$, suppose that
$(P_iP_{i+1}P_{i+2})(x,y)\ge\kappa\mu_{i+3}(y)$
for all $x\in V_i$ and $y\in V_{i+3}$.

Let $\mathcal C$ consist of the directed part-respecting cycles
$x_0x_1\cdots x_{c-1}x_0$ with $x_i\in V_i$ and $a_i(x_i,x_{i+1})>0$ for every $i$.
Then there is $\lambda:\mathcal C\to\mathbb R_{\ge0}$ satisfying
\begin{equation*}
 \sum_{\substack{C\in\mathcal C\\(x,y)\in E(C)}}\lambda(C)
      =a_i(x,y)
 \quad(i\in\mathbb Z/c\mathbb Z,\ x\in V_i,\ y\in V_{i+1}),
\end{equation*}
and $n^{2-c}/B_{\rm cyc}\le\lambda(C)\le B_{\rm cyc}n^{2-c}$ for all $C \in \mathcal{C}$.
\end{theorem}
\begin{proof}
\emph{Mixing.} Let $\epsilon:=1/10$. Each $P_i$ is a transition matrix from
$V_i$ to $V_{i+1}$, and local balance gives
$(\mu_iP_i)(y)=\sum_{x\in V_i}a_i(x,y)/M=d_{i+1}(y)/M=\mu_{i+1}(y)$.
Let $\nu$ and $\mu$ be probability distributions on a finite set with
$|\nu(x)-\mu(x)|\le h\mu(x)$ for all $x$, and let $R$ be a transition matrix
with $\mu R=\mu'$. (i)~Since $R$ is nonnegative,
$|(\nu R)(y)-\mu'(y)|\le h\mu'(y)$. (ii)~If also $R(x,y)\ge\kappa\mu'(y)$ for all
$x$ and $y$, then $R(x,y)=\kappa\mu'(y)+(1-\kappa)\widehat R(x,y)$ for a
transition matrix $\widehat R$ with $\mu\widehat R=\mu'$, and
$\nu R-\mu'=(1-\kappa)(\nu-\mu)\widehat R$ because $\nu-\mu$ has mass zero.
So the error is then at most $(1-\kappa)h\mu'(y)$.

For $j\notin J$, the upper bound in the hypotheses gives
$|P_j(x,y)-\mu_{j+1}(y)|\le(B+1)\mu_{j+1}(y)$. Let
$\{j,\ldots,j+\ell-1\}\cap J=\varnothing$. We apply~(ii), with the lower bound
in the hypotheses, to the successive groups of three factors after $P_j$,
and~(i) to the remaining factors. So each row of $P_j\cdots P_{j+\ell-1}$ differs from
$\mu_{j+\ell}$ by at most $(B+1)(1-\kappa)^{\lfloor(\ell-1)/3\rfloor}$ times
$\mu_{j+\ell}$, entrywise. By the choice of $t$,
$\lfloor(t-1)/3\rfloor\ge\log(10(B+1))/(-\log(1-\kappa))$, so this
coefficient is at most $\epsilon$ for $\ell\ge t$. Multiplication on the left
by transition matrices averages the rows, and multiplication on the right
preserves the bound by~(i), since $\mu_iP_i=\mu_{i+1}$. Hence
every product $R=P_i\cdots P_{i'-1}$ of consecutive transition matrices that
contains $t$ consecutive factors with indices outside $J$ satisfies
\begin{equation}
 |R(x,y)-\mu_{i'}(y)|\le\epsilon\,\mu_{i'}(y)
 \qquad(x\in V_i,\ y\in V_{i'}).
 \tag{Mix}\label{eq:long-capacities:mixing}
\end{equation}

\emph{Blocks.} Set $j_i:=i(4t+1)$ for $i=0,1,2$, $j_3:=c$ and
$\ell_i:=j_{i+1}-j_i$, so that $\ell_0=\ell_1=4t+1$ and
$\ell_2=c-8t-2\ge4t+2$. Let $I_i:=\{j_i,\ldots,j_{i+1}-1\}$ be the set of indices of the
transitions from $V_{j_i}$ to $V_{j_{i+1}}$, and set $X_i:=V_{j_i}$,
$d_i^{\rm bd}:=d_{j_i}$ and $\mu_i^{\rm bd}:=\mu_{j_i}$. Block indices are
read modulo three and class indices modulo $c$. For every $j\in I_i$, one of
the intervals $\{j_i,\ldots,j-1\}$ and $\{j+1,\ldots,j_{i+1}-1\}$ contains $t$
consecutive indices outside $J$. Otherwise, as $|J|\le1$, one of them would
have at most $t-1$ elements and the other at most $2t-1$, so
$|I_i|\le3t-1<\ell_i$.

Let $\mathcal T_i$ be the set of nonnegative matrices on $X_i\times X_{i+1}$
with row sums $d_i^{\rm bd}/3$ and column sums $d_{i+1}^{\rm bd}/3$. It is a
nonempty compact convex set: it is defined by linear constraints, its
elements are nonnegative with mass $M/3$, and it contains the matrix with
entries $d_i^{\rm bd}(x)d_{i+1}^{\rm bd}(z)/(3M)$.
Write $P^{I_i}:=P_{j_i}\cdots P_{j_{i+1}-1}$. As $I_i$ contains $t$
consecutive indices outside $J$, \eqref{eq:long-capacities:mixing} gives
$P^{I_i}(x,z)=(1\pm\epsilon)\mu_{i+1}^{\rm bd}(z)>0$.

\emph{The first path weighting.} Let $\mathcal P_i$ be the set of paths
$P=(x_{j_i},\ldots,x_{j_{i+1}})$ from $x_{j_i}\in X_i$ to
$x_{j_{i+1}}\in X_{i+1}$ with $x_j\in V_j$ and $a_j(x_j,x_{j+1})>0$ for every
$j\in I_i$. These are the paths through the distinct classes
$V_{j_i},\ldots,V_{j_{i+1}}$ in the graph of the pairs of positive capacity.
Path weightings of $\mathcal P_i$, their loads and their endpoint
matrices are as defined in Section~\ref{sec:writing:cyclic-fractional}. For
$Q\in\mathcal T_i$ and a path $P\in\mathcal P_i$ from $x$ to $z$, let
\begin{equation*}
 \rho_i^Q(P):=Q(x,z)
   \frac{\prod_{j\in I_i}P_j(x_j,x_{j+1})}{P^{I_i}(x,z)}.
\end{equation*}
The products of the transition probabilities of the paths from $x$ to $z$
sum to $P^{I_i}(x,z)$, so $\rho_i^Q$ has endpoint matrix $Q$. For $j\in I_i$,
let $r_j^Q(v,w)$ be the load of $\rho_i^Q$ on $(v,w)\in V_j\times V_{j+1}$,
that is, the total $\rho_i^Q$-weight of the paths using $(v,w)$. We claim
\begin{equation}
 r_j^Q(v,w)\le
 \frac{1+\epsilon}{3(1-\epsilon)}a_j(v,w)
 =\frac{11}{27}a_j(v,w)\le\frac12a_j(v,w).
 \label{eq:long-capacities:L2}
\end{equation}
This is clear if $a_j(v,w)=0$. Otherwise, let $P^-:=P_{j_i}\cdots P_{j-1}$ and
$P^+:=P_{j+1}\cdots P_{j_{i+1}-1}$, where an empty product is the identity
matrix, so that
\begin{equation*}
 r_j^Q(v,w)=P_j(v,w)\sum_{x\in X_i,\ z\in X_{i+1}}
       \frac{Q(x,z)P^-(x,v)P^+(w,z)}{P^{I_i}(x,z)}.
\end{equation*}
Recall that $Q$ has row sums $M\mu_i^{\rm bd}/3$ and column sums
$M\mu_{i+1}^{\rm bd}/3$. If $\{j+1,\ldots,j_{i+1}-1\}$ contains $t$
consecutive indices outside $J$, then~\eqref{eq:long-capacities:mixing} gives
$P^+(w,z)\le(1+\epsilon)\mu_{i+1}^{\rm bd}(z)\le
\frac{1+\epsilon}{1-\epsilon}P^{I_i}(x,z)$. Summing over $z$ with the row
sums of $Q$, and then over $x$ with $\mu_{j_i}P^-=\mu_j$, gives
$r_j^Q(v,w)\le\frac{1+\epsilon}{1-\epsilon}P_j(v,w)M\mu_j(v)/3$. Otherwise
$\{j_i,\ldots,j-1\}$ contains such indices, and~\eqref{eq:long-capacities:mixing}
gives $P^-(x,v)\le(1+\epsilon)\mu_j(v)$ and
$P^{I_i}(x,z)\ge(1-\epsilon)\mu_{i+1}^{\rm bd}(z)$. Summing over $x$ with the
column sums of $Q$, and then over $z$ with $\sum_zP^+(w,z)=1$, gives the same
bound. Since $P_j(v,w)M\mu_j(v)=a_j(v,w)$, this
proves~\eqref{eq:long-capacities:L2}.

\emph{The second path weighting.} For $j\in I_i$, let
$\widetilde a_j^Q:=a_j-r_j^Q$ and
$\widetilde d_j^Q(v):=\sum_w\widetilde a_j^Q(v,w)$.
By~\eqref{eq:long-capacities:L2}, $a_j/2\le\widetilde a_j^Q\le a_j$. The
capacities are locally balanced, and each path contributes equally to the
loads entering and leaving each of its internal vertices. So the residual
capacities are balanced at the internal classes of the block. As $\rho_i^Q$
has endpoint matrix $Q\in\mathcal T_i$, the residual capacities leaving each
$x\in X_i$ sum to $2d_i^{\rm bd}(x)/3$, and those entering each
$z\in X_{i+1}$ sum to $2d_{i+1}^{\rm bd}(z)/3$. Define
\begin{equation*}
 \widehat\Lambda_i^Q(P):=
 \frac{\widetilde d_{j_i}^Q(x_{j_i})}{2}
 \prod_{j\in I_i}
       \frac{\widetilde a_j^Q(x_j,x_{j+1})}
            {\widetilde d_j^Q(x_j)}
 \qquad(P\in\mathcal P_i).
\end{equation*}
By induction on $j$, using this balance, the paths through each $v\in V_j$
have total $\widehat\Lambda_i^Q$-weight $\widetilde d_j^Q(v)/2$ for $j\in I_i$.
Hence the paths using $(v,w)\in V_j\times V_{j+1}$ have total
$\widehat\Lambda_i^Q$-weight $\widetilde a_j^Q(v,w)/2$, for every $j\in I_i$.
So the endpoint matrix $H_i(Q)$ of $\widehat\Lambda_i^Q$ has row sums
$d_i^{\rm bd}/3$ and column sums $d_{i+1}^{\rm bd}/3$, that is,
$H_i(Q)\in\mathcal T_i$. Since $r_j^Q$ is linear in $Q$ and
$\widetilde d_j^Q\ge d_j/2\ge n/(2d)$, the map
$H_i:\mathcal T_i\to\mathcal T_i$ is continuous.

\emph{Compatible endpoint matrices.} For $H\in\mathcal T_{i+1}$ and
$H'\in\mathcal T_{i+2}$, the column sums of $H$ and the row sums of $H'$ both
equal $d_{i+2}^{\rm bd}/3>0$. So the composition $H\star H'$
in~\eqref{doLpart:eq:composition} is defined and continuous in $(H,H')$. It
has the row sums of $H$ and the column sums of $H'$, so its transpose lies in
$\mathcal T_i$. Hence the map
\begin{equation*}
 (Q_0,Q_1,Q_2)\longmapsto
 \bigl((H_1(Q_1)\star H_2(Q_2))^{\mathsf T},
       (H_2(Q_2)\star H_0(Q_0))^{\mathsf T},
       (H_0(Q_0)\star H_1(Q_1))^{\mathsf T}\bigr)
\end{equation*}
is a continuous self-map of the nonempty compact convex set
$\mathcal T_0\times\mathcal T_1\times\mathcal T_2$. Brouwer's fixed-point theorem (Theorem~\ref{thm:prelim:brouwer})
gives a fixed point $(Q_0,Q_1,Q_2)$. We write $H_i:=H_i(Q_i)$,
$\rho_i:=\rho_i^{Q_i}$, $\widehat\Lambda_i:=\widehat\Lambda_i^{Q_i}$,
$\widetilde a_j:=\widetilde a_j^{Q_i}$ and $\widetilde d_j:=\widetilde d_j^{Q_i}$
for $j\in I_i$.

\emph{Joining the paths.} Let $s\in\{0,1,2\}$.
By~\eqref{doLpart:eq:chain-joint}, applied to the chain $H_{s+1},H_{s+2}$
from $X_{s+1}$ through $X_{s+2}$ to $X_s$, the joint weighting
\begin{equation*}
 J_s(y_0,y_1,y_2):=
 \frac{H_{s+1}(y_{s+1},y_{s+2})H_{s+2}(y_{s+2},y_s)}
      {d_{s+2}^{\rm bd}(y_{s+2})/3}
 \qquad(y_i\in X_i)
\end{equation*}
has mass $M/3$, $(X_{s+1},X_{s+2})$ marginal $H_{s+1}$, $(X_{s+2},X_s)$
marginal $H_{s+2}$ and $(X_{s+1},X_s)$ marginal $H_{s+1}\star H_{s+2}$. By the
fixed point, its $(X_s,X_{s+1})$ marginal is $Q_s$. We apply
Lemma~\ref{doLpart:lem:conditional-realization} with $3$ playing the role of $k$, total mass $M/3$,
the class sequences $(V_{j_i},\ldots,V_{j_{i+1}})$, each with internal
classes, and the graph of the pairs of positive capacity. For these class sequences the path families are
$\mathcal P_0,\mathcal P_1,\mathcal P_2$, and concatenating one path from each
in cyclic order, with matching endpoints, gives precisely the cycles in
$\mathcal C$. The joint weighting $J_s$, the weighting $\rho_s$ on
$\mathcal P_s$ and $\widehat\Lambda_i$ on $\mathcal P_i$ for $i\ne s$ have
mass $M/3$, and the endpoint matrices $Q_s$ and $H_i$ of the path weightings
are the corresponding marginals of $J_s$. So the lemma gives a cycle weighting
$\Omega_s$ of $\mathcal C$ under which the cycles with a given subpath $P$ in
block $s$ have total weight $\rho_s(P)$, and those with a given subpath $P$ in
a block $i\ne s$ have total weight $\widehat\Lambda_i(P)$.

Let $\lambda:=\Omega_0+\Omega_1+\Omega_2$. For $j\in I_i$ and
$a_j(v,w)>0$, the cycles through $(v,w)$ have total weight
$r_j^{Q_i}(v,w)$ under $\Omega_i$ and $\widetilde a_j(v,w)/2$ under each of the
other two. So the cycles through $(v,w)$ have total $\lambda$-weight
$r_j^{Q_i}(v,w)+2\cdot\widetilde a_j(v,w)/2=a_j(v,w)$. No cycle in $\mathcal C$ uses a pair of capacity zero, so $\lambda$ has the
prescribed loads.

\emph{Bounds on individual weights.} The constants below depend only on $a$,
$d$, $c$ and $t$, and not on $n$, the capacities or $J$. On pairs of positive
capacity, $P_j(v,w)$ lies between $1/(adn)$ and $ad/n$, and
$\widetilde a_j(v,w)/\widetilde d_j(v)$ between $1/(2adn)$ and $2ad/n$.
As also $n/(2d)\le\widetilde d_{j_i}\le dn$, every $\widehat\Lambda_i(P)$ with
$P\in\mathcal P_i$ lies between positive constant multiples of $n^{1-\ell_i}$.
As $n^2/d\le M\le dn^2$, for $x\in X_i$ and $z\in X_{i+1}$ the value
$P^{I_i}(x,z)=(1\pm\epsilon)\mu_{i+1}^{\rm bd}(z)$ lies between
$(1-\epsilon)/(d^2n)$ and $(1+\epsilon)d^2/n$. As $P^{I_i}(x,z)>0$, some path
of $\mathcal P_i$ runs from $x$ to $z$, and hence $H_i(x,z)>0$. So $J_s>0$ for
every $s$, and its $(X_s,X_{s+1})$ marginal $Q_s$ is positive.

Let $C=x_0x_1\cdots x_{c-1}x_0\in\mathcal C$, with subpath $P_C^{(i)}$ in
$\mathcal P_i$. Since $J_s>0$, substituting $J_s$ and $\rho_s$
in~\eqref{doLpart:eq:conditional-cycle-weight} cancels the positive entries
of the endpoint matrices and gives
\begin{equation*}
 \Omega_s(C)=
 \frac{\prod_{j\in I_s}P_j(x_j,x_{j+1})}
      {P^{I_s}(x_{j_s},x_{j_{s+1}})}\cdot
 \frac{\widehat\Lambda_{s+1}(P_C^{(s+1)})\,
       \widehat\Lambda_{s+2}(P_C^{(s+2)})}
      {d_{s+2}^{\rm bd}(x_{j_{s+2}})/3}.
\end{equation*}
The first factor, the two path weights and the last denominator lie between
positive constant multiples of $n^{1-\ell_s}$, $n^{1-\ell_{s+1}}$,
$n^{1-\ell_{s+2}}$ and $n$, respectively. Since $\ell_0+\ell_1+\ell_2=c$, each
$\Omega_s(C)$, and hence $\lambda(C)$, lies between positive constant
multiples of $n^{2-c}$.
\end{proof}

\section{A fractional weighting for the successor encoding}\label{sec:four:successor-weights}

We obtain the initial weights for the successor encoding from one application
of Theorem~\ref{thm:four:long-capacities} to a $c$-cyclic graph whose classes
are copies of the vertex set (see the proof of
Theorem~\ref{thm:four:successor-kernel}).
Lemma~\ref{lem:four:random-regularization}, applied to the bipartite graph
between any two consecutive classes, gives capacities close to one on all its
edges, with the same sum $k$ at every vertex of each of these bipartite graphs.
So the capacities are locally balanced. Before the restriction to
$(b,\pi)$-separated tuples, the resulting cycle weighting gives every edge
between consecutive classes a load equal to its capacity, and the cycles
through each vertex of a class have total weight $k$.

\begin{lemma}
\label{lem:four:random-regularization}
Let $\beta>0$. There are $C,\eta_0>0$ such that the following holds for every
$0<\eta<\eta_0$. Let $d\in\mathbb R$, and let $B$ be a bipartite graph with
parts $A_1$ and $A_2$, where $|A_1|=|A_2|=m\ge1$, with minimum degree at least
$(1/2+\beta)m$ and degrees in $[d-\eta m,d+\eta m]$.
Then there is $w:E(B)\to[1-C\sqrt\eta,1]$ with $\sum_{e\in E_B(v)}w(e)=k$ for
every $v\in A_1\cup A_2$, where $k:=d-\sqrt\eta m$.
\end{lemma}
The proof is given in Appendix~\ref{app:proof:lem-four-random-regularization}.

\begin{theorem}
\label{thm:four:successor-kernel}
For every $0<\beta<1/2$, there is an integer $c_{\rm succ}(\beta)$
such that the following holds for every integer $c\ge c_{\rm succ}(\beta)$.
There is $B_{\rm succ}>1$ such that, for every
$\tau>0$, there is $\varepsilon_0>0$ with the following property.
For every integer $b\ge0$ there is an integer $n_0$ such that the
following holds.

Let $G$ be a simple graph on $V$, $|V|=n\ge n_0$, and let
$D\in\mathbb R$ satisfy $d_G(v)=D\pm \varepsilon_0n$ for all $v\in V$. Suppose
$\delta(G)\ge(1/2+\beta)n$. Let $\pi$ be a permutation
of $V$.
Let $\mathcal T_K$ be the family of $(b,\pi)$-separated tuples
$\mathbf x=(x_0,\ldots,x_{c-1})$ (Definition~\ref{def:new:permutation-intervals})
whose physical edges $x_0x_1,\ldots,x_{c-2}x_{c-1},x_{c-1}\pi(x_0)$ belong to $G$.
The associated auxiliary cycle has arcs $(x_i\to x_{i+1},0)$
for $0\le i<c-1$ and $(x_{c-1}\to x_0,K)$.
Then there is a weighting $\lambda_K:\mathcal T_K\to\mathbb R_{\ge0}$
with the following properties. In the two positional estimates below,
$(x,y)$ ranges over ordered pairs with $\{x,y\}\in E(G)$.
At an unmarked position,
\begin{equation*}
 \sum_{\mathbf x:x_i=x,\ x_{i+1}=y}\lambda_K(\mathbf x)=1\pm\tau
 \quad(0\le i<c-1,\ \operatorname{dist}_\pi(x,y)>b).
\end{equation*}
At the closing position $i=c-1$, each ordered edge $(x,y)$ with
$\operatorname{dist}_\pi(x,\pi^{-1}(y))>b$ corresponds to the auxiliary arc $x\to\pi^{-1}(y)$, and
\begin{equation*}
 \sum_{\mathbf x:x_{c-1}=x,\ \pi(x_0)=y}\lambda_K(\mathbf x)=1\pm\tau
 \quad(\operatorname{dist}_\pi(x,\pi^{-1}(y))>b).
\end{equation*}
Moreover,
\begin{equation*}
 \sum_{\mathbf x:x_i=v}\lambda_K(\mathbf x)=(1\pm\tau)D
 \quad(0\le i<c,\ v\in V),\qquad
 B_{\rm succ}^{-1}n^{2-c}\le\lambda_K(\mathbf x)\le B_{\rm succ}n^{2-c}
 \quad(\mathbf x\in\mathcal T_K).
\end{equation*}

\end{theorem}
\begin{proof}
Set $t_\beta:=1+3\lceil\log30/(-\log(1-\beta/2))\rceil$ and
$c_{\rm succ}(\beta):=12t_\beta+4$, and fix an integer $c\ge c_{\rm succ}(\beta)$.
Let $B_{\rm succ}$ be the constant $B_{\rm cyc}$ of Theorem~\ref{thm:four:long-capacities}
for this $c$, with $2$, $\beta/2$, $2$, $2$ and $t_\beta$ playing the roles of
$B$, $\kappa$, $a$, $d$ and $t$. Let $C_{\rm reg}$ be the constant $C$ of
Lemma~\ref{lem:four:random-regularization} with $\beta/2$ playing the role of
$\beta$. Given $\tau>0$, choose $0<\varepsilon_0\ll\eta\ll\tau,\beta,1/c$. For
$b\ge0$, let $n_0$ be sufficiently large in terms of $b$ and these constants.

Let $V_i:=V\times\{i\}$ for $0\le i<c$. For $0\le i<c-1$, join $(x,i)$ to
$(y,i+1)$ precisely when $xy\in E(G)$, and join $(x,c-1)$ to $(y,0)$ precisely
when $x\pi(y)\in E(G)$. Denote the resulting $c$-cyclic graph by
$\widetilde G$, and write $\widetilde G_i:=\widetilde G[V_i,V_{i+1}]$, with
indices modulo $c$. In each $\widetilde G_i$, every vertex $(x,j)$ has degree
$d_G(x)$, except that $(y,0)$ has degree $d_G(\pi(y))$ in
$\widetilde G_{c-1}$. So each $\widetilde G_i$ has minimum degree at least
$(1/2+\beta)n$ and all its degrees are $D\pm\varepsilon_0n$.
Let $\mathcal T\subseteq V^c$ be the set of tuples
$\mathbf x=(x_0,\ldots,x_{c-1})$ with
$x_0x_1,\ldots,x_{c-2}x_{c-1},x_{c-1}\pi(x_0)\in E(G)$. Mapping $\mathbf x$ to
the cycle through $(x_0,0),\ldots,(x_{c-1},c-1)$ identifies $\mathcal T$ with
the set of part-respecting $C_c$'s of $\widetilde G$. The entries $x_i$ may
repeat, but the vertices $(x_i,i)$ lie in distinct classes.

We apply Lemma~\ref{lem:four:random-regularization} to each $\widetilde G_i$,
with $\beta/2$, $n$ and $D$ playing the roles of $\beta$, $m$ and $d$. It gives
$w_i:E(\widetilde G_i)\to[1-C_{\rm reg}\sqrt\eta,1]$ with
$\sum_{e\in E_{\widetilde G_i}(u)}w_i(e)=k$ for every $u\in V_i\cup V_{i+1}$,
where $k:=D-\sqrt\eta n$. As
$D\ge\delta(G)-\varepsilon_0n\ge(1/2+\beta-\varepsilon_0)n$, the hierarchy
gives $k\ge(1/2+\beta/2)n$, and $k\le n$ as $w_i\le1$.

For $u\in V_i$ and $u'\in V_{i+1}$, let $a_i(u,u'):=w_i(uu')$ if
$uu'\in E(\widetilde G_i)$, and $a_i(u,u'):=0$ otherwise. These capacities are
locally balanced with $d_i\equiv k$, the distributions $d_i/M$ in
Theorem~\ref{thm:four:long-capacities} are uniform, and $P_i=a_i/k$. As
$C_{\rm reg}\sqrt\eta\le1/2$ by the hierarchy, the positive capacities lie in
$[1/2,1]$. Together with $n/2\le k\le n$, this gives the conditions on the
capacities and on $d_i$ with $a$ and $d$ of Theorem~\ref{thm:four:long-capacities} equal to $2$, and $P_i\le1/k\le2/n$ gives the upper
bound with $2$ playing the role of $B$.
Let $u\in V_i$ and $u''\in V_{i+2}$. For every $u'\in V_{i+1}$, the capacities
$a_i(u,u')$ and $a_{i+1}(u',u'')$ lie in $[0,1]$, so their product is at least
$a_i(u,u')+a_{i+1}(u',u'')-1$. Summing over $u'$, with
$\sum_{u'}a_i(u,u')=k=\sum_{u'}a_{i+1}(u',u'')$, gives
$(P_iP_{i+1})(u,u'')\ge(2k-n)/k^2\ge\beta/n$. Since every column of $P_{i+2}$
sums to one, every entry of $P_iP_{i+1}P_{i+2}$ is at least $\beta/n$, which
gives the lower bound with $\beta/2$ playing the role of $\kappa$. So
Theorem~\ref{thm:four:long-capacities} applies with $\varnothing$ playing the role of $J$. Every edge
of $\widetilde G$ has positive capacity, so the family $\mathcal C$ of the
theorem corresponds to $\mathcal T$. Thus the theorem gives
$\lambda:\mathcal T\to\mathbb R_{\ge0}$ with load exactly
$w_i(e)\in[1-C_{\rm reg}\sqrt\eta,1]$ on each edge $e$ of $\widetilde G_i$,
and with $B_{\rm succ}^{-1}n^{2-c}\le\lambda(\mathbf x)\le B_{\rm succ}n^{2-c}$
for every $\mathbf x\in\mathcal T$. For all $i$ and $v\in V$, every tuple with
$x_i=v$ uses exactly one edge of $\widetilde G_i$ at $(v,i)$, so these tuples
have total weight exactly $\sum_{u'\in V_{i+1}}a_i((v,i),u')=k$.

Let $\lambda_K$ be the restriction of $\lambda$ to the set
$\mathcal T_K$ of $(b,\pi)$-separated tuples in $\mathcal T$. Each vertex of
$V$ is within $\pi$-distance $b$ of at most $2b+1$ vertices. So, among the
tuples in $\mathcal T$ with prescribed $(b,\pi)$-separated entries at two
positions, at most $O_{c,b}(n^{c-3})$ are not separated, and among those with a
prescribed entry at one position, at most $O_{c,b}(n^{c-2})$. By the upper
bound on $\lambda$, the restriction lowers each required edge load by
$O_{\beta,c,b}(1/n)$ and each total weight at a prescribed vertex and position
by $O_{\beta,c,b}(1)$. At the closing position, the prescribed entries are
$x_{c-1}=x$ and $x_0=\pi^{-1}(y)$, which the statement takes to be
$(b,\pi)$-separated. Hence, by the hierarchy and $n\ge n_0$, the required edge
loads of $\lambda_K$ lie in
$[1-C_{\rm reg}\sqrt\eta-O_{\beta,c,b}(1/n),1]\subseteq[1-\tau,1+\tau]$, and,
as $D-k=\sqrt\eta n\le2\sqrt\eta D$, the total weights at a prescribed vertex
and position lie in $[k-O_{\beta,c,b}(1),k]\subseteq[(1-\tau)D,D]$.
Restriction does not change individual weights, so they lie between
$B_{\rm succ}^{-1}n^{2-c}$ and $B_{\rm succ}n^{2-c}$.
\end{proof}

\section{Marked cycle weights with prescribed arc loads}\label{sec:marked_cycle_weights}

We now obtain marked cycle
weights with prescribed arc loads close to one in the rim digraph left after
sampling and edge deletion. In contrast with
Section~\ref{sec:four:successor-weights}, where the proof chooses capacities close to one on all edges of the
cyclic graph, the marked arcs are now much sparser than the unmarked arcs, and
the prescribed loads, which need not be constant, must be realized exactly.

The prescribed loads must satisfy two necessary identities. At every vertex,
the total incoming load equals the total outgoing load, and over all arcs, the
total unmarked load is $c-1$ times the total marked load. Under the degree and
cut assumptions below, we distribute the unmarked loads among $c-1$ positions
(Step~1). This gives locally balanced capacities on a graph with $c$ copies of
the vertex set, in which every marked arc goes
from the last copy to the first, at position~$c-1$ (Step~2).
Theorem~\ref{thm:four:long-capacities}, with this position excluded from the
mixing assumptions, gives cycle weights realizing these capacities.
Discarding the cycles that contain two copies of one vertex, or copies of two vertices that are not separated, changes the
arc loads only slightly (Step~3). A hyperplane separation argument
(Theorem~\ref{thm:prelim:separation}) then realizes the prescribed arc loads
exactly, with every remaining cycle receiving weight between positive constant
multiples of $n^{2-c}$ (Step~4).

\begin{theorem}[Hyperplane separation theorem~{\cite[Corollary~11.4.2]{Rockafellar1970}}]\label{thm:prelim:separation}
Let $E$ be a finite-dimensional real inner-product space,
let $C\subseteq E$ be nonempty, closed and convex, and let $z\in E\setminus C$.
Then there are $x\in E$ and $b\in\mathbb R$ such that
$\langle x,y\rangle\le b<\langle x,z\rangle$ for all $y\in C$. Consequently, for every $z\in E$, $z\in C$ if and
only if
$\langle x,z\rangle\le\sup_{y\in C}\langle x,y\rangle$ for every $x\in E$.
\end{theorem}

\begin{theorem}
\label{thm:capacity:marked-numerical}
Let $\alpha>0$ and $0<p_{\rm rim}<1/2$.
There is $c_0=c_0(\alpha,p_{\rm rim})$ such that for every integer
$c\ge c_0$ there are $\varepsilon,\kappa>0$ and $B_{\rm cap}>1$ as follows.
For every integer $b\ge1$ there is $n_0\in\mathbb N$ such that the
following holds for every integer $n\ge n_0$ and every
$p\in[p_{\rm rim},1/2)$.

Let $V$ have size $n$, let $\pi$ be a permutation of $V$, and let
$R^0,R^K$ be digraphs on $V$.
The arcs of $R^j$ have type $j$. Let $R:=R^0\mathbin{\dot\cup}R^K$.
The physical image map from \eqref{eq:physical:image-map} satisfies
$\operatorname{phys}(x\to y,0)=\{x,y\}$ and
$\operatorname{phys}(x\to y,K)=\{x,\pi(y)\}$.
Assume that $\operatorname{phys}$ is injective on $E(R)$
and $\operatorname{dist}_\pi(x,y)>b$ for every arc $x\to y$ of $R$.
For some real $D\in[n/2,2n]$, suppose
\begin{equation*}
d^\pm_{R^0}(v)=pD\pm \varepsilon n,\qquad
 d^\pm_{R^K}(v)=pD/(c-1)\pm \varepsilon n\quad(v\in V),
\end{equation*}
\begin{equation}
 |N^+_{R^0}(x)\cap N^-_{R^0}(y)|\ge\alpha p^2n
       \quad(x,y\in V,\ x\ne y).
 \label{eq:capacity:paths}
\end{equation}
Let
\begin{equation}
 \delta_{\rm cut}:=\min\{\alpha/16,p/128\},\qquad h_{\rm cut}:=\alpha p/16.
 \label{eq:capacity:cuts}
\end{equation}
Suppose that the bipartite representation $J_0$ of $R^0$, with parts $V_{\rm out}$ and $V_{\rm in}$,
satisfies the $(\delta_{\rm cut},h_{\rm cut})$ large-cut condition (Definition~\ref{gls:large-cut-condition}).
Let $w:E(R)\to\mathbb R_{\ge0}$ satisfy
$\|w-\mathbf1\|_\infty\le\kappa$ and
\begin{equation}
 \sum_{e\text{ leaves }v}w(e)=\sum_{e\text{ enters }v}w(e)\quad(v\in V),
 \qquad
 \sum_{e\in E(R^0)}w(e)=(c-1)\sum_{e\in E(R^K)}w(e).
 \tag{Flow}\label{eq:capacity:balance}
\end{equation}
Let $\mathcal C$ consist of the directed $c$-cycles $C$ in $R$ with exactly
one type-$K$ arc, a $(b,\pi)$-separated vertex set and
$|\operatorname{phys}(E(C))|=c$. Then there exists $\lambda:\mathcal C\to\mathbb R_{\ge0}$ such that
\begin{equation}
 \sum_{C\ni e}\lambda(C)=w(e)\quad(e\in E(R)),\qquad
 B_{\rm cap}^{-1}n^{2-c}\le\lambda(C)\le B_{\rm cap}n^{2-c}\quad(C\in\mathcal C).
 \tag{Cyc}\label{eq:capacity:cycle-weights}
\end{equation}
\end{theorem}
\begin{proof}
\startlocalclaims
We may replace $\alpha$ by $\alpha':=\min\{\alpha,1/8\}$, and so assume $\alpha\le1/8$,
taking for $\alpha$ the constants chosen below for $\alpha'$. Indeed, under this
replacement the bound $\alpha p^2n$ in \eqref{eq:capacity:paths} and, by
\eqref{eq:capacity:cuts}, $\delta_{\rm cut}$ and $h_{\rm cut}$ do not increase. So
\eqref{eq:capacity:paths} and the large-cut condition on $J_0$ for $\alpha$ imply those
for $\alpha'$, and the conclusion does not involve $\alpha$.
Set $B_*:=100/p_{\rm rim}$, $\kappa_{\rm mix}:=\alpha/200$,
$t:=1+3\lceil\log(10(B_*+1))/(-\log(1-\kappa_{\rm mix}))\rceil$ and
$c_0:=12t+4$, and fix an integer $c\ge c_0$. Set
$\delta_*:=\min\{\alpha/16,p_{\rm rim}/128\}$, $h_*:=\alpha p_{\rm rim}/16$,
$q_*:=p_{\rm rim}/(2(c-1))$, $d_*:=(c-1)q_*$, $A_0:=24/(\delta_*d_*)$,
$B_0:=2/h_*$, $\varepsilon:=\kappa_1:=1/(8(c-1)^2A_0B_0)$,
$\rho:=\varepsilon+\kappa_1$, $s:=A_0\rho$ and $\kappa:=\kappa_1/4$.
Let $K_0$ be the constant $B_{\rm cyc}$ of Theorem~\ref{thm:four:long-capacities} for
this $c$, with $B_*$, $\kappa_{\rm mix}$, $2(c-1)$, $3(c-1)/p_{\rm rim}$ and $t$
playing the roles of $B$, $\kappa$, $a$, $d$ and $t$. Set
$a_{\rm pos}:=\kappa_1/(4c)$ and $B_{\rm cap}:=K_0+1/a_{\rm pos}$. For an
integer $b\ge1$, set $K_3:=(c-1)c^2(2b+1)K_0$ and
$n_0:=\lceil\max\{10/p_{\rm rim},2K_3/\kappa\}\rceil$.
Since $p\ge p_{\rm rim}$, \eqref{eq:capacity:cuts} gives $\delta_*\le\delta_{\rm cut}$
and $h_*\le h_{\rm cut}$, so $J_0$ also satisfies the $(\delta_*,h_*)$ large-cut condition. In Steps 1--3 we assume only
$\|w-\mathbf1\|_\infty\le\kappa_1$ instead of $\|w-\mathbf1\|_\infty\le\kappa$.

\paragraph{Step 1: Splitting the unmarked capacity among positions.}
Set $M:=\sum_{e\in E(R^K)}w(e)$ and $q:=pD/(c-1)$, so that
$q_*n\le q\le n/(c-1)$.

The uniform split $w/(c-1)$ on $E(R^0)$ need not make the capacities of Step~2
locally balanced, because the marked load entering a vertex can differ from
its unmarked outgoing load divided by $c-1$. The next claim corrects it.

\begin{localclaim}\label{clm:capacity:position-splitting}
There are positive functions $d_0,\ldots,d_{c-1}$ on $V$ and
$f_0,\ldots,f_{c-2}$ on $E(R^0)$ such that
\begin{equation*}
\begin{gathered}
 d_0(v)=\sum_{\substack{e\in E(R^K)\\\operatorname{head}(e)=v}}w(e),\qquad
 d_{c-1}(v)=\sum_{\substack{e\in E(R^K)\\\operatorname{tail}(e)=v}}w(e)\quad(v\in V),\\
 \sum_{v\in V}d_j(v)=M\quad(0\le j\le c-1),
\end{gathered}
\end{equation*}
\begin{equation}
\begin{aligned}
 \sum_{j=0}^{c-2}f_j(e)&=w(e)&& (e\in E(R^0)),\\
 \sum_{\substack{e\in E(R^0)\\\operatorname{tail}(e)=v}}f_j(e)&=d_j(v),\qquad
 \sum_{\substack{e\in E(R^0)\\\operatorname{head}(e)=v}}f_j(e)=d_{j+1}(v)
       && (v\in V,\ 0\le j\le c-2),
\end{aligned}
\label{eq:capacity:position-sums}
\end{equation}
and
\begin{equation}
\begin{gathered}
 \frac1{2(c-1)}\le f_j(e)\le\frac2{c-1}
       \quad(e\in E(R^0),\ 0\le j\le c-2),\\
 0.9q\le d_j(v)\le1.1q
       \quad(v\in V,\ 0\le j\le c-1).
\end{gathered}
 \label{eq:capacity:position-bounds}
\end{equation}
\end{localclaim}
\begin{proof}[Proof of Claim~\ref{clm:capacity:position-splitting}]
For $v\in V$, let $O(v)$ and $I(v)$ be the total $w$-weights of the arcs of
$R^0$ leaving and entering $v$, and let $d_w^{K,+}(v)$ and $d_w^{K,-}(v)$ be
those of the arcs of $R^K$ leaving and entering $v$.
Equation~\eqref{eq:capacity:balance} gives
$O(v)-I(v)=d_w^{K,-}(v)-d_w^{K,+}(v)$ and $\sum_vO(v)=(c-1)M$. Define
\begin{equation*}
d_0(v):=d_w^{K,-}(v),\qquad d_{c-1}(v):=d_w^{K,+}(v),\qquad d_j(v):=\frac{O(v)-d_w^{K,-}(v)}{c-2}\quad(1\le j\le c-2).
\end{equation*}
The balance identities and the definitions give
\begin{equation}
 \sum_{v\in V}d_j(v)=M\quad(0\le j\le c-1),\qquad
 \sum_{j=0}^{c-2}d_j(v)=O(v),\quad
 \sum_{j=1}^{c-1}d_j(v)=I(v).
 \label{eq:capacity:position-totals}
\end{equation}
Each in- or outdegree in either digraph is at most $n$. Thus $O$ and $I$
differ from $(c-1)q$ by at most $\rho n$, and $d_w^{K,-}$ and $d_w^{K,+}$
differ from $q$ by at most $\rho n$. Hence
\begin{equation}
 |d_j(v)-q|\le2\rho n\le q/10
       \quad(v\in V,\ 0\le j\le c-1).
 \label{eq:capacity:demand-error}
\end{equation}
In particular $M>0$.

For $0\le j<c-2$, the corrections to $w|_{R^0}/(c-1)$ required at position
$j$ (see Step~2) are $\Delta_j^+(v):=d_j(v)-O(v)/(c-1)$ for the outgoing sums and
$\Delta_j^-(v):=d_{j+1}(v)-I(v)/(c-1)$ for the incoming sums. By
\eqref{eq:capacity:position-totals} each of these functions has total zero,
and by \eqref{eq:capacity:demand-error} $\|\Delta_j^\pm\|_\infty\le3\rho n$.
The corrections may be negative, so we realize them as the vertex sums of a
nonnegative weighting of $R^0$ minus the constant weighting $s$. Set
$\bar d:=|E(R^0)|/n$. The degree bounds imply $\bar d\ge d_*n/2$ and
$d^\pm_{R^0}(v)=\bar d\pm2\varepsilon n$. We prescribe the demands
$g_j^\pm(v):=s\,d^\pm_{R^0}(v)+\Delta_j^\pm(v)$. They have common total
$s|E(R^0)|$, and
$|g_j^\pm(v)-s\bar d|/(s\bar d)\le4\varepsilon/d_*+6/(A_0d_*)\le\delta_*/2$.
In particular the demands are positive. After division by $B_0s$, their common
total is $|E(R^0)|/B_0\le h_*n^2/2$. We apply
Lemma~\ref{lem:prelim:normalized-demands} to $J_0$, with both part sizes $n$,
with $h_*$ and $\delta_*$ playing the roles of $h$ and
$\delta$, and with demands $g_j^+/(B_0s)$ on $V_{\rm out}$ and $g_j^-/(B_0s)$ on
$V_{\rm in}$. The lemma
gives $Z_j:E(J_0)\to[0,1]$ with these sums at the vertices. Let
$\beta_{R^0}:E(R^0)\to E(J_0)$ send each arc $x\to y$ to its edge
$x_{\rm out}y_{\rm in}$, and set
\begin{equation*}
 f_j(e):=\frac{w(e)}{c-1}+B_0sZ_j(\beta_{R^0}(e))-s
       \quad(e\in E(R^0),\ 0\le j<c-2).
\end{equation*}
At each $v$, the correction $B_0sZ_j\circ\beta_{R^0}-s$ has outgoing sum
$g_j^+(v)-s\,d_{R^0}^+(v)=\Delta_j^+(v)$ and, likewise, incoming sum
$\Delta_j^-(v)$. On each arc of $R^0$ its absolute value is at most $B_0s$,
since $B_0\ge1$ and $0\le Z_j\le1$.

Define $f_{c-2}:=w|_{R^0}-\sum_{j<c-2}f_j$.
By~\eqref{eq:capacity:position-totals}, it has outgoing sums $d_{c-2}$ and
incoming sums $d_{c-1}$, which proves \eqref{eq:capacity:position-sums}. Since
$f_{c-2}$ is $w|_{R^0}/(c-1)$ minus the sum of the $c-2$ corrections, for every
$0\le j\le c-2$ we have
$|f_j(e)-1/(c-1)|\le\kappa_1/(c-1)+(c-2)B_0s\le1/(2(c-1))$. Together
with~\eqref{eq:capacity:demand-error}, this proves
\eqref{eq:capacity:position-bounds}.
\end{proof}

\paragraph{Step 2: Cycle weights on the copied graph.}
Let $V_j:=V\times\{j\}$ for $0\le j<c$, with indices modulo $c$. We call $x$
the \emph{underlying vertex} of $(x,j)$, and the transition from $V_j$ to $V_{j+1}$
\emph{position}~$j$. For each arc $e$ from $x$ to $y$ in $R^0$ and each
$0\le j\le c-2$, the pair $((x,j),(y,j+1))$, the \emph{copy} of $e$ at position~$j$, has
capacity $f_j(e)$. For each arc $e$ from $x$ to $y$ in $R^K$, its copy
$((x,c-1),(y,0))$ has capacity $w(e)$. All other pairs have capacity zero.
Since each of $R^0$ and $R^K$ has at most one arc from $x$ to $y$, these
capacities are well defined. We call the pairs
of positive capacity the arcs of the \emph{copied graph}.
By~\eqref{eq:capacity:position-sums} and the definitions of $d_0$ and
$d_{c-1}$, the incoming and outgoing capacities at $(v,j)$ both sum to
$d_j(v)$. We index the rows and columns of the transition matrices by $V$: $P_j(x,y)$ is the
capacity from $(x,j)$ to $(y,j+1)$ divided by $d_j(x)$. Let
$\mu_j(v):=d_j(v)/M$, as in
Theorem~\ref{thm:four:long-capacities} for these capacities. As $q=pD/(c-1)$ and
$D\in[n/2,2n]$, \eqref{eq:capacity:position-bounds} gives
$1/(2n)\le\mu_j(v)\le2/n$ for every $j$, and
$1/(6pn)\le P_j(x,y)\le5/(pn)$ for $0\le j\le c-2$ and $x\to y$ in $R^0$.
In particular $P_j(x,y)\le B_*\mu_{j+1}(y)$ for $0\le j\le c-2$. For
$0\le j\le c-3$ and $x\ne y$, \eqref{eq:capacity:paths} gives
$(P_jP_{j+1})(x,y)\ge\alpha p^2n/(6pn)^2=\alpha/(36n)$. For $0\le j\le c-4$
and arbitrary $x,y$, we omit the intermediate vertex $z=y$, so that this bound
applies to every remaining term:
\begin{equation*}
 (P_jP_{j+1}P_{j+2})(x,y)
 \ge\frac{\alpha}{36n}\sum_{z\ne y}P_j(x,z)
 =\frac{\alpha}{36n}\bigl(1-P_j(x,y)\bigr)
 \ge\frac{\alpha}{36n}\left(1-\frac5{p_{\rm rim}n}\right)
 \ge\kappa_{\rm mix}\mu_{j+3}(y)
\end{equation*}
since $n\ge n_0\ge10/p_{\rm rim}$. Every positive capacity lies in
$[1/(2(c-1)),2]$, and $p_{\rm rim}n/(3(c-1))\le d_j(v)\le2n/(c-1)$ for all $v$
and $j$. So Theorem~\ref{thm:four:long-capacities} applies to these capacities,
with the parameters used for $K_0$ and with $\{c-1\}$ playing the role of $J$. Let
$\widetilde{\mathcal C}$ be the set of directed part-respecting cycles of the
copied graph. The theorem gives a weighting $\omega_{\rm cp}$ of
$\widetilde{\mathcal C}$ whose loads are the capacities, with
$0<\omega_{\rm cp}(\widetilde C)\le K_0n^{2-c}$ for every
$\widetilde C\in\widetilde{\mathcal C}$.

\paragraph{Step 3: Restriction to separated cycles.}
We retain a cycle in $\widetilde{\mathcal C}$ precisely when its underlying vertices are
distinct and pairwise at $\pi$-distance greater than $b$. Fix an arc
$e\in E(R)$ and a position $j$ at which it has a copy. In a cycle through this
copy, the vertices in $V_j$ and $V_{j+1}$ are the copies of the tail and head of $e$, which are at
$\pi$-distance greater than $b$. So a discarded cycle through this copy has
two vertices that are copies of the same vertex of $V$ or of two vertices at $\pi$-distance at most $b$, and at
least one of them lies outside $V_j\cup V_{j+1}$. Each vertex of $V$ is
within $\pi$-distance $b$ of at most $2b+1$ vertices, including itself. Such a cycle is
determined by the pair of classes, with the second one outside
$V_j\cup V_{j+1}$ (at most $c^2$ choices), by its vertices in the other $c-3$
classes outside $V_j\cup V_{j+1}$ (at most $n^{c-3}$ choices), and by its vertex
in the second class (at most $2b+1$ choices, since the underlying vertices of its
vertices in the two classes are equal or at $\pi$-distance at most $b$). Hence at most $c^2(2b+1)n^{c-3}$ discarded cycles
contain this copy of $e$, and their total weight is at most
$c^2(2b+1)K_0/n$.

A retained cycle contains at most one copy of each arc of $R$, because its
underlying vertices are distinct. It gives a directed $c$-cycle of $R$ with exactly one
type-$K$ arc and a $(b,\pi)$-separated vertex set, whose $c$ physical images
are distinct because $\operatorname{phys}$ is injective. So it gives a cycle
in $\mathcal C$. Conversely, each $C\in\mathcal C$ gives a retained cycle
$\widetilde C$: we place the copy of the head of its type-$K$ arc in $V_0$ and
follow $C$. These two maps are inverse to each other. Define
$\lambda_{\rm sep}(C):=\omega_{\rm cp}(\widetilde C)$. For $e\in E(R)$, let
$\ell_e$ be the total $\omega_{\rm cp}$-weight of the discarded cycles through
copies of $e$, each counted once for each copy of $e$ that it contains. The
loads of $\omega_{\rm cp}$ on the copies of $e$ sum to $w(e)$,
by~\eqref{eq:capacity:position-sums} for $e\in E(R^0)$. Hence
\begin{equation*}
 \sum_{C\ni e}\lambda_{\rm sep}(C)=w(e)-\ell_e\qquad(e\in E(R)).
\end{equation*}
An unmarked arc has copies at $c-1$ positions and a marked arc at one. So
$0\le\ell_e\le K_3/n$, while
$\lambda_{\rm sep}(C)\le K_0n^{2-c}$.

\paragraph{Step 4: Exact arc loads and positive weights.}
Let $S\subseteq\mathbb R^{E(R)}$ be the subspace defined by
\eqref{eq:capacity:balance}. For $C\in\mathcal C$, let $\chi_C$ be its
arc-incidence vector. Since $C$ enters and leaves each of its vertices once
and has $c-1$ unmarked arcs and one marked arc, $\chi_C\in S$. By Steps 1--3,
for every $w'\in S$ with $\|w'-\mathbf1\|_\infty\le\kappa_1$ there is a cycle
weighting on $\mathcal C$ with weights in $[0,K_0n^{2-c}]$ whose arc loads
differ from $w'$ by at most $K_3/n$.

We give every $C\in\mathcal C$ the preliminary weight $a_{\rm pos}n^{2-c}$,
with arc-load vector
$\mathbf v:=a_{\rm pos}n^{2-c}\sum_{C\in\mathcal C}\chi_C\in S$. Each arc
belongs to at most $cn^{c-2}$ cycles in $\mathcal C$, since such a cycle is
determined by its other $c-2$ vertices in cyclic order and by its type-$K$
arc. So $\|\mathbf v\|_\infty\le ca_{\rm pos}=\kappa_1/4$. Consider the compact
convex set
\begin{equation*}
 Z:=\left\{
 \sum_{C\in\mathcal C}\lambda_0(C)\chi_C:
 0\le\lambda_0(C)\le K_0n^{2-c}
 \right\}\subseteq S.
\end{equation*}
We show that $w-\mathbf v\in Z$ whenever $w\in S$ and
$\|w-\mathbf1\|_\infty\le\kappa$.

Suppose otherwise. The hyperplane separation theorem
(Theorem~\ref{thm:prelim:separation}), applied in $S$, gives a nonzero
$\mathbf x\in S$ such that
$\langle\mathbf x,w-\mathbf v\rangle>\max_{\mathbf y\in Z}\langle\mathbf x,\mathbf y\rangle$.
Let
$d_{\mathbf x}:=\max\{\langle\mathbf x,\mathbf z\rangle:\mathbf z\in S,\ \|\mathbf z\|_\infty\le1\}$,
attained at $\mathbf z$. Then $d_{\mathbf x}>0$, since $\mathbf x/\|\mathbf x\|_\infty$
lies in this unit ball. As the unit ball is symmetric,
$|\langle\mathbf x,\mathbf h\rangle|\le d_{\mathbf x}\|\mathbf h\|_\infty$ for
every $\mathbf h\in S$. The vector $w':=w-\mathbf v+\kappa\mathbf z$ lies in
$S$, and $\|w'-\mathbf1\|_\infty\le\kappa+\kappa_1/4+\kappa=3\kappa_1/4$. So
Steps 1--3 give $\mathbf y\in Z$ with $\|\mathbf y-w'\|_\infty\le K_3/n$.
Applying the preceding bound to $\mathbf y-w'\in S$, we obtain
$\langle\mathbf x,\mathbf y\rangle\ge\langle\mathbf x,w-\mathbf v\rangle+(\kappa-K_3/n)d_{\mathbf x}$.
As $n\ge n_0$, we have $K_3/n<\kappa$, which contradicts the
choice of $\mathbf x$. Hence $w-\mathbf v\in Z$. Choose coefficients
$\lambda_0(C)$ representing $w-\mathbf v$ in $Z$. Then
$\lambda(C):=\lambda_0(C)+a_{\rm pos}n^{2-c}$ has arc-load vector $w$ and lies
in $[a_{\rm pos}n^{2-c},(a_{\rm pos}+K_0)n^{2-c}]$. As $a_{\rm pos}<1$, we have
$B_{\rm cap}^{-1}\le a_{\rm pos}$ and $a_{\rm pos}+K_0\le B_{\rm cap}$, so
$\lambda$ satisfies \eqref{eq:capacity:cycle-weights}.
\end{proof}

\paragraph{The graph case of Joos and K\"uhn.}
We now prove the graph case of~\cite[Theorem~1.3]{JK2022}: for every
$\epsilon>0$ there is $c_1$ such that the fractional threshold
$\delta^*_{C_c}$ of Section~\ref{sec:four:bounded-cycle-weights} is at most
$1/2+\epsilon$ for every $c\ge c_1$. We may assume $\epsilon<1/2$, since the
claim for $\epsilon$ implies it for every larger value. Set
$t:=1+3\lceil\log(1090/9)/(-\log(1-27\epsilon/500))\rceil$ and $c_1:=12t+4$.
Fix $c\ge c_1$, and let $B_{\rm cyc}>1$ be the constant of
Theorem~\ref{thm:four:long-capacities} for this $c$, with $100/9$,
$27\epsilon/500$, $4/3$, $8/3$ and $t$ playing the roles of $B$, $\kappa$, $a$,
$d$ and $t$. Let $G$ be an $n$-vertex graph with $\delta(G)\ge(1/2+\epsilon)n$,
where $n>4c^2B_{\rm cyc}$. For $w:E(G)\to[3/4,5/4]$, take $c$ disjoint copies of $V(G)$,
indexed modulo $c$, and give the pair $((x,i),(y,i+1))$ capacity $w(xy)$
whenever $xy\in E(G)$.
We call the $2c$ pairs $((x,i),(y,i+1))$ and $((y,i),(x,i+1))$,
$i\in\mathbb Z/c\mathbb Z$, the \emph{copied pairs} of $xy$. These capacities are locally balanced. Every positive value of $P_i$ and every
value of $\mu_i$ in Theorem~\ref{thm:four:long-capacities} lies between
$3/(10n)$ and $10/(3n)$.
Since also $|N_G(x)\cap N_G(z)|\ge2\epsilon n$ for all $x,z$, the capacity,
degree and transition hypotheses of that theorem hold with the parameters
fixed above and with $\varnothing$ playing the role of $J$. For the triple
products, note that every entry of $P_{i+1}P_{i+2}$ is at least
$2\epsilon n(3/(10n))^2$ and every row of $P_i$ sums to one. So the theorem
gives weights in $[n^{2-c}/B_{\rm cyc},B_{\rm cyc}n^{2-c}]$ to the part-respecting cycles all of
whose pairs have positive capacity, with loads equal to the capacities.

The two vertices of a copied pair are copies of distinct vertices of $G$, so at most $c^2n^{c-3}$
cycles through it contain two copies of the same vertex. Removing them lowers the load at
each copied pair by at most $c^2B_{\rm cyc}/n$. Each remaining cycle is a copy of a
$c$-cycle of $G$. We give each $c$-cycle of $G$ the average weight of its $2c$
copies, one for each starting vertex and direction, none of which was
removed. A copy of a cycle through an edge $e$ uses exactly one of the $2c$
copied pairs of $e$, so the resulting load at $e$ is the average of the
remaining loads at these pairs. Hence the new weights lie in
$[n^{2-c}/B_{\rm cyc},B_{\rm cyc}n^{2-c}]$ and their loads differ from $w$ by at most $c^2B_{\rm cyc}/n$.

Let $Z\subseteq\mathbb R^{E(G)}$ be the compact convex set of load vectors of
weightings of the $c$-cycles of $G$ with all weights in
$[n^{2-c}/B_{\rm cyc},B_{\rm cyc}n^{2-c}]$. If $\mathbf1\notin Z$, then
the hyperplane separation theorem (Theorem~\ref{thm:prelim:separation})
gives a nonzero vector $\mathbf x$ with
$\langle\mathbf x,\mathbf1\rangle>\max_{\mathbf y\in Z}\langle\mathbf x,\mathbf y\rangle$.
The construction above for $w(e):=1+\operatorname{sgn}(x_e)/4$ gives
$\mathbf y\in Z$ with
$\langle\mathbf x,\mathbf y\rangle\ge\langle\mathbf x,\mathbf1\rangle+(1/4-c^2B_{\rm cyc}/n)\|\mathbf x\|_1$,
a contradiction as $n>4c^2B_{\rm cyc}$. Hence $\mathbf1\in Z$, and $G$ has
a fractional $C_c$-decomposition with all weights in
$[n^{2-c}/B_{\rm cyc},B_{\rm cyc}n^{2-c}]$. Since the bound $n>4c^2B_{\rm cyc}$ depends only on $\epsilon$
and $c$, this gives $\delta^*_{C_c}\le1/2+\epsilon$ for every $c\ge c_1$.

\section{Local interval sampling and neighborhood estimates}
\label{sec:four:local-intervals}

We record two elementary tools for neighborhood intersections and cuts, and
then define the interval samples used throughout the proof. At each hub,
independent random variables select intervals of length $d$ along the cycles
of $\pi$, give some of them a color, and give colors to some of the spokes at the
vertices outside the extended intervals of the colored ones
(Definition~\ref{def:four:local-interval-law}).
Lemma~\ref{lem:interval:raw-law} gives the exact distribution of the color of
each spoke, and the independence of these colors across hubs and at vertices
with pairwise $\pi$-distances greater than $3d$. The construction follows the INTERVALS subroutine of Keevash and Staden and the steps of their DIGRAPH subroutine that choose the spokes~\cite[Sections~4--5]{KeevashStaden2022}, but our construction uses one length $d$,
and at each hub the intervals may start at any vertex rather than at the
startpoints of one partition into intervals. It also deletes no
interval, which keeps the distributions exact. Concentration
estimates for these samples are stated in later sections, for example in
Section~\ref{subsec:completion:reference-estimates}.

\subsection{Stability of neighborhood counts}
\begin{lemma}
\label{lem:pr:rt1-stability}
Let $A$ be a finite set, let $A_0\subseteq A$, let $k\ge0$ be
an integer and let $t\ge0$. For $i\in[k]$, let
$N_i,N_i'\subseteq A$ satisfy $|N_i\triangle N_i'|\le t$.
Let $C:=A_0\cap\bigcap_{i=1}^kN_i$ and $C':=A_0\cap\bigcap_{i=1}^kN_i'$, where an empty intersection is $A$.
Then
\begin{equation*}
 |C\triangle C'|\le kt.
\end{equation*}
\end{lemma}
\begin{proof}
The symmetric difference $C\triangle C'$ is contained in
$\bigcup_{i=1}^k(N_i\triangle N_i')$, so its size is at most $kt$.
\end{proof}

\subsection{Cut bounds from edge counts}

\begin{lemma}
\label{lem:cn:large-cuts-from-edge-counts}
Let $0<\alpha<1/2$, $0<p_*\le p\le1$, $0<\nu\le1$
and $0<\delta\le\min\{\alpha/4,\nu/8\}$. Let
$G$ be a bipartite graph with parts $A_1$ and $A_2$, let $J\subseteq G$, and set
$a:=|A_1|>0$, $b:=|A_2|>0$. Suppose that $d_G(x)\ge(1/2+\alpha)b$ and $d_J(x)\ge\nu b$
for all $x\in A_1$, that $d_G(z)\ge(1/2+\alpha)a$ and $d_J(z)\ge\nu a$ for all $z\in A_2$,
and that
\begin{equation}
 e_J(S,T)\ge p\,e_G(S,T)-\frac{p_*\alpha}4|S||T|
 \label{eq:cn:relative-cut-input}
\end{equation}
for all $S\subseteq A_1$ and $T\subseteq A_2$ with $|S|>\nu a/4$ and $|T|>\nu b/4$.
Then $J$ satisfies the large-cut condition
\eqref{eq:cuts:large} with parameters $\delta,h_0$, where
$h_0:=\tfrac12\min\{\nu,p_*\alpha\}$.
\end{lemma}
\begin{proof}
Let $S\subseteq A_1$ and $T\subseteq A_2$ satisfy
$|S|/a+|T|/b>1-2\delta$, and set $s_1:=|S|/a$ and $s_2:=|T|/b$. Suppose
first that $\min\{s_1,s_2\}\le\nu/4$. Then $\max\{s_1,s_2\}>1-\nu/4-2\delta\ge
1-\nu/2$. If $s_2>1-\nu/2$, then each $x\in S$ has at least
$\nu b-(b-|T|)>\nu b/2$ neighbors in $T$ in $J$, so
$e_J(S,T)\ge(\nu/2)b|S|$. Similarly, if $s_1>1-\nu/2$, then
$e_J(S,T)\ge(\nu/2)a|T|$. If instead $s_1,s_2>\nu/4$, then
\eqref{eq:cn:relative-cut-input} applies. As $\max\{s_1,s_2\}>1/2-\delta$, the same count with
the minimum degrees of $G$ gives $e_G(S,T)\ge(\alpha-\delta)\min\{b|S|,a|T|\}$.
Since $p\ge p_*$ and $|S||T|\le\min\{b|S|,a|T|\}$, we obtain
$e_J(S,T)\ge(p_*(\alpha-\delta)-p_*\alpha/4)\min\{b|S|,a|T|\}$.
The coefficient is at least $p_*\alpha/2$ because $\delta\le\alpha/4$.
Together with the first case, this proves the cut bound with
$h_0=\tfrac12\min\{\nu,p_*\alpha\}$.
\end{proof}

\subsection{Interval samples}
\begin{definition}[Successor intervals]\label{gls:successor-intervals-and-extended-disjointness}
Let $\pi$ be a permutation of a finite set $V$.
For $a\in V$ and a positive integer $m$ smaller than the length
of its $\pi$-cycle, the~\emph{interval} of length $m$ starting at $a$ is $I:=\{\pi^t(a):0\le t<m\}$.
Its\phantomsection\label{gls:successor-intervals-and-extended-disjointness:extended}~\emph{terminal successor} is the vertex $I^+:=\pi^m(a)$,
and its~\emph{extended interval} is $I\cup\{I^+\}$.
For\phantomsection\label{gls:successor-intervals-and-extended-disjointness:disjointness} a family $\mathcal I$ of intervals of $\pi$, the extended intervals are pairwise disjoint precisely when
\begin{equation}\label{eq:interval:extended-disjointness}
 (I\cup\{I^+\})\cap(J\cup\{J^+\})=\varnothing\qquad(I,J\in\mathcal I,\ I\ne J).
\end{equation}
\end{definition}

Let $d\ge2$ be an integer, let $V,W$ be disjoint finite sets,
and let $\pi$ be a permutation of $V$ with $L_\pi>10d$.
We write $n:=|V|$, and let $I_a$ be the interval of length $d$
starting at $a$, so $I_a^+=\pi^d(a)$. Let $\Gamma,\Sigma$ be disjoint finite color sets,
neither containing the symbol $\bot$, which stands for no color. Let $q_g:W\to[0,1]$, $g\in\Gamma$, and
$s_j:W\to[0,1]$, $j\in\Sigma$, be fixed functions satisfying,
for every $w\in W$,
\begin{equation*}
Q(w):=\sum_{g\in\Gamma}q_g(w)\le1/8,\qquad
 \sum_{j\in\Sigma}s_j(w)\le\overline q(w):=1-(1+1/d)Q(w).
\end{equation*}
Let $a_d:=1/(2d+1)$ and $r_d:=a_d(1-a_d)^{2d}$.

\begin{definition}[Raw interval sample]\label{gls:raw-interval-sample}\label{def:four:local-interval-law}
Let $A_{w,a}\sim\operatorname{Bernoulli}(a_d)$ and $G_{w,a}$,
$(w,a)\in W\times V$, be mutually independent random variables with
\begin{equation*}
 \Pr(G_{w,a}=g)=q_g(w)/(dr_d)\quad(g\in\Gamma),\qquad
 \Pr(G_{w,a}=\bot)=1-Q(w)/(dr_d).
\end{equation*}
Let $(B_{w,x})_{(w,x)\in W\times V}$ be independent random variables,
independent of the family $(A_{w,a},G_{w,a})_{(w,a)\in W\times V}$, with
\begin{equation*}
 \Pr(B_{w,x}=j)=s_j(w)/\overline q(w)\quad(j\in\Sigma),\qquad
 \Pr(B_{w,x}=\bot)=1-\sum_j s_j(w)/\overline q(w).
\end{equation*}
For each $w\in W$, let
\begin{equation*}
 K_w:=\{a\in V:A_{w,a}=1,\ A_{w,b}=0
       \text{ for every }b\ne a\text{ with }\operatorname{dist}_\pi(a,b)\le d\}.
\end{equation*}
We define $\mathcal X_w^g:=\{I_a:a\in K_w,\ G_{w,a}=g\}$.
The arrays $(\mathcal X_w^g)_{w\in W,g\in\Gamma}$ and
$(B_{w,x})_{w\in W,x\in V}$ form the \emph{raw interval sample}
with parameters $(q_g),(s_j)$.
\end{definition}
We\phantomsection\label{gls:raw-interval-sample:variables} call $A_{w,a}$ the \emph{activation variables}, $G_{w,a}$ the
\emph{start-color variables} and $B_{w,x}$ the \emph{label-color variables},
and the elements of $\Gamma$ and $\Sigma$ the \emph{interval colors} and the
\emph{label colors}.
For $d\ge2$ we have $dr_d=\frac d{2d+1}(1+1/(2d))^{-2d}>\frac25\cdot\frac13>\frac18$,
since $(1+1/(2d))^{2d}<e$. So $Q(w)\le1/8$ gives
$\sum_{g\in\Gamma}\Pr(G_{w,a}=g)=Q(w)/(dr_d)<1$. Also $\overline q(w)\ge13/16$, so the assumption
$\sum_{j\in\Sigma}s_j(w)\le\overline q(w)$ gives
$\sum_{j\in\Sigma}\Pr(B_{w,x}=j)\le1$. Distinct $a,b\in K_w$ satisfy
$\operatorname{dist}_\pi(a,b)>d$, so their extended intervals are disjoint,
since a common vertex $\pi^i(a)=\pi^j(b)$ with $0\le i,j\le d$ would give
$\operatorname{dist}_\pi(a,b)\le d$. Thus
\eqref{eq:interval:extended-disjointness} holds for the intervals at each hub.

For\phantomsection\label{gls:spoke-color-assignment-from-intervals} $w\in W$ and $g\in\Gamma$, let
\begin{equation*}
 X_w^g:=\bigcup\mathcal X_w^g,\qquad
 \overline X_w:=V\setminus\bigcup_{g\in\Gamma}
                  \bigcup_{I\in\mathcal X_w^g}(I\cup\{I^+\}),
\end{equation*}
so that $X_w^g$ is the union of the intervals of color $g$ at $w$, and
$\overline X_w$ is the set of vertices outside the extended intervals of all
colors at $w$. With the label-color variables $B_{w,x}$, we define
\begin{equation}
 \sigma_{\mathcal X}(xw):=
 \begin{cases}
 g,&x\in X_w^g\quad(g\in\Gamma),\\
 B_{w,x},&x\in\overline X_w,\\
 \bot,&\text{otherwise}.
 \end{cases}
 \label{eq:interval:assignment}
\end{equation}
The sets $X_w^g$, $g\in\Gamma$, and $\overline X_w$ are pairwise disjoint,
because the extended intervals at a hub are disjoint and each interval has at
most one color, so \eqref{eq:interval:assignment} is well defined.

\begin{lemma}\label{lem:interval:raw-law}
For a raw interval sample and every $w\in W$ and $x\in V$,
\begin{equation*}
\begin{aligned}
 \Pr(x\in X_w^g)&=q_g(w) &&(g\in\Gamma),\\
 \Pr(x\in\overline X_w)&=\overline q(w),\\
 \Pr(\sigma_{\mathcal X}(xw)=j)&=s_j(w) &&(j\in\Sigma).
\end{aligned}
\end{equation*}
For fixed $w\in W$ and $x\in V$, the value $\sigma_{\mathcal X}(xw)$ is
determined by $A_{w,\pi^k(x)}$ $(-2d\le k\le d)$, $G_{w,\pi^k(x)}$
$(-d\le k\le0)$ and $B_{w,x}$.
For each $w\in W$ and each $(3d,\pi)$-separated set $S\subseteq V$,
the random variables $\sigma_{\mathcal X}(xw)$, $x\in S$, are jointly independent.
The vectors $(\sigma_{\mathcal X}(xw))_{x\in V}$ are independent
as $w$ varies.
\end{lemma}
\begin{proof}
Fix $w\in W$ and $x\in V$. A vertex $a$ lies in $K_w$ precisely when
$A_{w,a}=1$ and $A_{w,\pi^j(a)}=0$ for $1\le|j|\le d$. Since $L_\pi>10d$,
these $2d+1$ activation variables are distinct, so
$\Pr(a\in K_w)=a_d(1-a_d)^{2d}=r_d$. The start-color variable $G_{w,a}$ is
independent of the activation variables, so
$\Pr(I_a\in\mathcal X_w^g)=r_d\Pr(G_{w,a}=g)=q_g(w)/d$. The vertex $x$ lies
in $I_a$ exactly for the $d$ starts $a=\pi^{-t}(x)$ with $0\le t<d$, and it is
the terminal successor of $I_a$ exactly for $a=\pi^{-d}(x)$. The events
$\{I_{\pi^{-t}(x)}\in\mathcal X_w^g\}$, $0\le t\le d$, $g\in\Gamma$, are
mutually exclusive, because distinct selected intervals have disjoint
extended intervals and each interval has at most one color. Thus
\begin{equation*}
 \Pr(x\in X_w^g)=d\frac{q_g(w)}d=q_g(w),\qquad
 \Pr(x\notin\overline X_w)=\frac{d+1}{d}\sum_{g\in\Gamma}q_g(w)
                         =1-\overline q(w).
\end{equation*}
The event $x\in\overline X_w$ is determined by the activation and start-color
variables, so it is independent of $B_{w,x}$. Hence, for $j\in\Sigma$,
$\Pr(\sigma_{\mathcal X}(xw)=j)=\overline q(w)\Pr(B_{w,x}=j)=s_j(w)$.

The extended intervals that may contain $x$ start at $\pi^{-t}(x)$,
$0\le t\le d$, and whether such a start lies in $K_w$ depends on the
activation variables within $\pi$-distance $d$ of it. So
$\sigma_{\mathcal X}(xw)$ is determined by
$(A_{w,\pi^k(x)})_{-2d\le k\le d}$, $(G_{w,\pi^k(x)})_{-d\le k\le0}$ and
$B_{w,x}$. For a $(3d,\pi)$-separated set $S$, these collections are disjoint
as $x$ ranges over $S$, so the variables $\sigma_{\mathcal X}(xw)$, $x\in S$,
are jointly independent. Collections at different hubs are disjoint, which
proves the independence of the vectors indexed by $w$.
\end{proof}

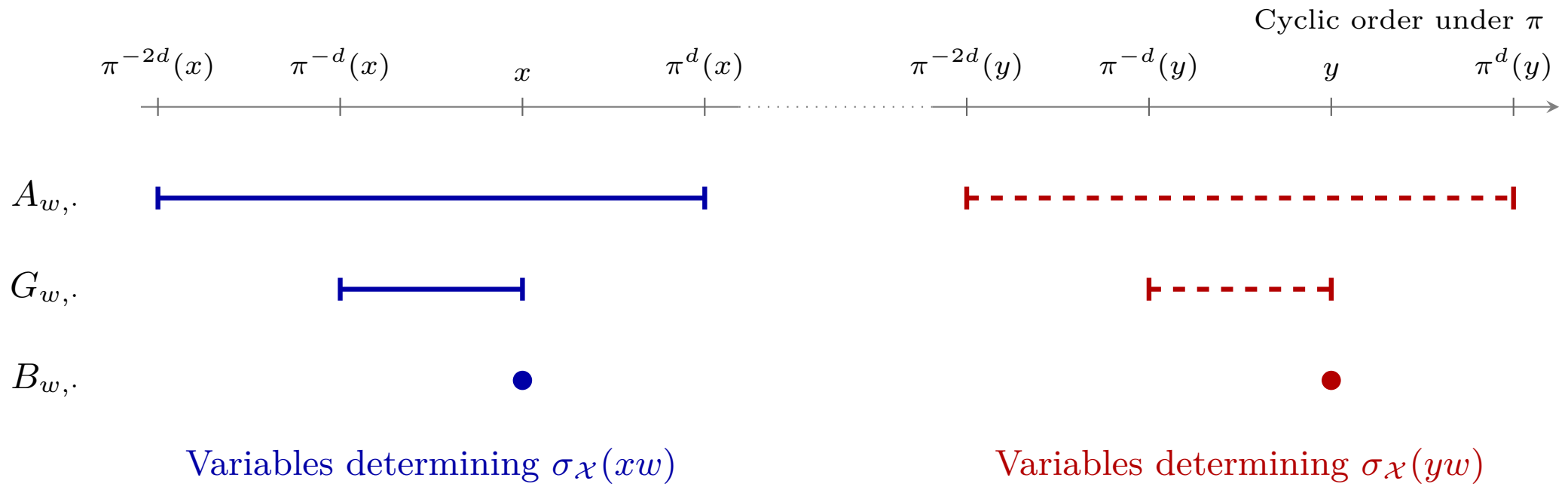
\begin{figure}[htbp]
\centering
\begin{tikzpicture}[x=1cm,y=1cm,font=\small,>=stealth,
 first/.style={blue!65!black,very thick},
 second/.style={red!70!black,very thick,dashed},
 dot/.style={circle,fill,inner sep=1.7pt}]
\draw[black!50] (1.05,2.1)--(6.3,2.1);
\draw[black!50,dotted] (6.3,2.1)--(8,2.1);
\draw[->,black!50] (8,2.1)--(13.5,2.1);
\node[anchor=east,font=\scriptsize] at (13.5,2.85) {Cyclic order under $\pi$};
\foreach \p/\lab in {1.2/{\pi^{-2d}(x)},2.8/{\pi^{-d}(x)},4.4/{x},6/{\pi^d(x)},8.3/{\pi^{-2d}(y)},9.9/{\pi^{-d}(y)},11.5/{y},13.1/{\pi^d(y)}} {
 \draw[black!60] (\p,2.02)--(\p,2.18);
 \node[font=\scriptsize,above=3pt] at (\p,2.1) {$\lab$};
}
\node[anchor=east] at (.65,1.3) {$A_{w,\cdot}$};
\node[anchor=east] at (.65,.5) {$G_{w,\cdot}$};
\node[anchor=east] at (.65,-.3) {$B_{w,\cdot}$};
\draw[first] (1.2,1.3)--(6,1.3);
\draw[second] (8.3,1.3)--(13.1,1.3);
\draw[first] (2.8,.5)--(4.4,.5);
\draw[second] (9.9,.5)--(11.5,.5);
\foreach \p/\h in {1.2/1.3,6/1.3,2.8/.5,4.4/.5} {
 \draw[first] (\p,\h-.1)--(\p,\h+.1);
}
\foreach \p/\h in {8.3/1.3,13.1/1.3,9.9/.5,11.5/.5} {
 \draw[red!70!black,very thick] (\p,\h-.1)--(\p,\h+.1);
}
\node[dot,blue!65!black] at (4.4,-.3) {};
\node[dot,red!70!black] at (11.5,-.3) {};
\node[blue!65!black] at (3.6,-1.05) {Variables determining $\sigma_{\mathcal X}(xw)$};
\node[red!70!black] at (10.7,-1.05) {Variables determining $\sigma_{\mathcal X}(yw)$};
\end{tikzpicture}
\caption{Dependence ranges at a fixed hub $w$ along one $\pi$-cycle.}
\label{fig:interval:dependence-ranges}
\end{figure}

By \eqref{eq:interval:assignment}, $\sigma_{\mathcal X}(xw)=g$ exactly when
$x\in X_w^g$, so Lemma~\ref{lem:interval:raw-law} also gives
$\Pr(\sigma_{\mathcal X}(xw)=g)=q_g(w)$ for $g\in\Gamma$. For $w\in W$ and $a\in V$, let $\xi_{w,a}:=(A_{w,a},G_{w,a},B_{w,a})$. By
Lemma~\ref{lem:interval:raw-law}, $\sigma_{\mathcal X}(xw)$ is
determined by the at most $3d+1$ vectors $\xi_{w,\pi^k(x)}$,
$-2d\le k\le d$. Changing $\xi_{w,a}$ can affect only the
$\sigma_{\mathcal X}(xw)$ with $x=\pi^k(a)$, $-d\le k\le2d$, which are at most
$3d+1$ values. Figure~\ref{fig:interval:dependence-ranges} shows the variables
that determine $\sigma_{\mathcal X}(xw)$ and $\sigma_{\mathcal X}(yw)$ for two
vertices $x,y$ on the same $\pi$-cycle.

\section{Signed corrections in bipartite graphs}\label{sec:four:signed-corrections}

This section does not use the interval samples of
Section~\ref{sec:four:local-intervals}, to which
Section~\ref{sec:four:completion-samples} returns.
The next lemma expresses an edge weighting with zero sum at every vertex as a
sum of alternating weightings on $4$-cycles. Its bound on the total absolute
coefficient at each edge will control the change to individual wheel weights
in Theorem~\ref{thm:weights:marked-numerical}. Spreading the value of each edge
over the $4$-cycles through it gives an operator $T$ such that $Tz$ is an
explicit combination of alternating weightings on $4$-cycles. On weightings
with zero sum at every vertex, $E:=I-T$ is bounded but need not be small,
whereas $E^2$ is small by hypotheses \textup{(i)}--\textup{(iii)} below and
the assumption $\delta+D/a+1/b\le\delta_0$. Since
$T(I+E)=I-E^2$, the operator $I+E$ is an approximate inverse of $T$ on these
weightings, and the series $\sum_{j\ge0}T(I+E)E^{2j}z$ recovers every such
weighting $z$.

\begin{lemma}
\label{lem:four:sparse-alternating}
Let $0<p_*\le1$. There are $\delta_0,C>0$, depending only on $p_*$,
with the following property. Let $H$ be bipartite with parts $A,B$
of positive sizes $a,b$, let $p\in[p_*,1]$, $\delta\ge0$, and let
$D\ge1$ be an integer. Suppose that
\begin{enumerate}[label=\textup{(\roman*)}]
\item $d_H(u)=(p\pm\delta)a$ for every $u\in B$,
\item for $k\in\{2,3\}$ and distinct $u_1,\ldots,u_k\in B$,
$\left|\bigcap_{i=1}^kN_H(u_i)\right|=(p^k\pm\delta)a$, and \item for every $x\in A$, there is $E_x\subseteq A$,
$|E_x|\le D$,
such that $|N_H(x)\cap N_H(y)|=p^2b\pm \delta p^2b$ for all $y\in A\setminus E_x$. \end{enumerate}
Assume $\delta+D/a+1/b\le\delta_0$. Let
\begin{equation*}
 \vec{\mathcal C}_4(H):=
 \{(x,u,y,v):x\ne y\in A,\ u\ne v\in B,\ xu,yu,yv,xv\in E(H)\},
\end{equation*}
where each $Q=(x,u,y,v)$ is an ordered $4$-cycle with edge set
$E(Q):=\{xu,yu,yv,xv\}$. Writing $\ind_e$ for the unit vector at
$e$ in $\mathbb R^{E(H)}$, set
$\delta_Q:=\ind_{xu}-\ind_{yu}+\ind_{yv}-\ind_{xv}$.
For every $z:E(H)\to\mathbb R$ with
$\sum_{e\ni v}z(e)=0$ for all $v\in A\cup B$, there is
$t:\vec{\mathcal C}_4(H)\to\mathbb R$ such that
\begin{equation*}
 z=\sum_{Q\in\vec{\mathcal C}_4(H)}t(Q)\delta_Q,\qquad
 \sum_{\substack{Q\in\vec{\mathcal C}_4(H)\\e\in E(Q)}}|t(Q)|
 \le C\|z\|_\infty\quad(e\in E(H)).
\end{equation*}
\end{lemma}
\begin{proof}
Set $\delta_0:=p_*^6/80$ and $C:=8p_*^{-3}+48p_*^{-6}$.
We identify $\mathbb R^{E(H)}$ with the subspace of $\mathbb R^{A\times B}$
supported on $E(H)$, extending edge weightings by zero, and we also write
$\ind_{xu}$ for the coordinate vector of $(x,u)\in A\times B$. Let
$H_{xu}:=\ind_{\{xu\in E(H)\}}$ and $\epsilon:=\delta+D/a+1/b$, so that
$\epsilon\le\delta_0\le1$. Define
\begin{equation}
 Tz:=\frac1{abp^3}
 \sum_{\substack{x,y\in A\\u,v\in B}}
 H_{xu}H_{yu}H_{yv}H_{xv}z(xu)
 (\ind_{xu}-\ind_{yu}+\ind_{yv}-\ind_{xv}).
 \label{eq:sparse-alternating:S1}
\end{equation}
Terms with $x=y$ or $u=v$ contribute the zero vector. Hence
$Tz=\sum_{Q\in\vec{\mathcal C}_4(H)}t_z(Q)\delta_Q$, where
$t_z(x,u,y,v):=z(xu)/(abp^3)$, and $Tz$ has zero sum at every vertex. An
edge has four possible positions in $Q$, with at most $ab$ choices of $Q$ in
each, so
$\sum_{Q:\,e\in E(Q)}|t_z(Q)|\le4p_*^{-3}\|z\|_\infty$ for every $e\in E(H)$.
It remains to invert $T$, with a bounded inverse, on the space
$\mathcal Z_H$ of all $z\in\mathbb R^{A\times B}$ that vanish off $E(H)$ and
satisfy $\sum_{e\ni v}z(e)=0$ for every $v\in A\cup B$.

Write $c_A(x,y):=|N_H(x)\cap N_H(y)|$ and $c_B(u,v):=|N_H(u)\cap N_H(v)|$.
Let $z\in\mathcal Z_H$ and $xu\in E(H)$. We expand $(Tz)(xu)$ according to
the position of $xu$ in the summation tuple $(x',u',y',v')$
of~\eqref{eq:sparse-alternating:S1}, allowing $x'=y'$ or $u'=v'$, since such
tuples contribute zero in total.
\begin{itemize}
\item $xu=x'u'$. The contribution is
$\frac{z(xu)}{abp^3}\sum_{y\in N_H(u)}c_A(x,y)$. By (i) and (iii), and since
$c_A(x,y)\le b$ for the at most $D$ vertices $y\in E_x$, the sum is
$(p\pm\delta)a\cdot(1\pm\delta)p^2b\pm Db$. So the contribution is
$z(xu)\pm3p_*^{-3}\epsilon|z(xu)|$, as $\delta+D/a\le\epsilon\le1$.
\item $xu=y'u'$. The contribution is $-\frac1{abp^3}\sum_yz(yu)c_A(x,y)$.
Replacing $c_A(x,y)$ by $p^2b$ gives zero, since $\sum_yz(yu)=0$, and (iii)
bounds the error by $p_*^{-3}\epsilon\|z\|_\infty$.
\item $xu=x'v'$. The contribution is $-\frac1{abp^3}\sum_vz(xv)c_B(u,v)$.
Replacing $c_B(u,v)$ by $p^2a$ gives zero, since $\sum_vz(xv)=0$. For
$v\ne u$, (ii) bounds the error. The diagonal term $v=u$ changes by
$|z(xu)||d_H(u)-p^2a|/(abp^3)\le\|z\|_\infty/(bp_*^3)$, and $1/b\le\epsilon$.
So the error is at most $p_*^{-3}\epsilon\|z\|_\infty$.
\item $xu=y'v'$. The contribution is
\begin{equation*}
 (Kz)(xu):=\frac{H_{xu}}{abp^3}
             \sum_{y\in A,v\in B}H_{xv}H_{yu}z(yv).
\end{equation*}
This defines a linear operator $K$ on $\mathbb R^{A\times B}$. For every $z$,
the function $Kz$ is supported on $E(H)$, and
$\|Kz\|_\infty\le p_*^{-3}\|z\|_\infty$. The operator $K$ need not be small on
$\mathcal Z_H$, but its square is.
\end{itemize}
Hence, with $L:=T-I-K$,
\begin{equation}
 Tz=z+Kz+Lz,\qquad
 \|Lz\|_\infty\le5p_*^{-3}\epsilon\|z\|_\infty\qquad(z\in\mathcal Z_H).
 \label{eq:sparse-alternating:S3}
\end{equation}
Direct substitution gives
\begin{equation}
 (K^2z)(xu)=\frac{H_{xu}}{a^2b^2p^6}
                  \sum_{s\in A,w\in B}z(sw)F(x,u;s,w),
 \label{eq:sparse-alternating:S4}
\end{equation}
where
\begin{equation*}
 F(x,u;s,w):=\sum_{v\in B}H_{xv}H_{sv}
                   |N_H(u)\cap N_H(v)\cap N_H(w)|.
\end{equation*}
Let $w\ne u$. The terms with $v\in\{u,w\}$ contribute at most $2a$ to
$F(x,u;s,w)$, and (ii) applies to the other terms. So
$F(x,u;s,w)=ap^3c_A(x,s)\pm(\delta ab+2a)$, and if also $s\notin E_x$, then
(iii) gives $F(x,u;s,w)=abp^5\pm4(\delta+1/b)ab$. For all $s,w$ we have
$|F(x,u;s,w)|\le ab$. Replacing every $F$
in~\eqref{eq:sparse-alternating:S4} by $abp^5$ gives zero, since
$\sum_{s,w}z(sw)=0$, and at most $Db+a$ pairs have $s\in E_x$ or $w=u$.
Consequently
\begin{equation}
 \|K^2z\|_\infty\le5p_*^{-6}\epsilon\|z\|_\infty\qquad(z\in\mathcal Z_H).
 \label{eq:sparse-alternating:S5}
\end{equation}

Let $E:=I-T$. Since $T$ maps $\mathcal Z_H$ into itself, so does $E$.
By~\eqref{eq:sparse-alternating:S3}, the bound on $K$ and $\epsilon\le1$,
$\|Ez\|_\infty\le6p_*^{-3}\|z\|_\infty$ for $z\in\mathcal Z_H$. Applying
\eqref{eq:sparse-alternating:S3} to $z$ and to $Ez$ gives
$E^2z=K^2z+KLz-L(Ez)$, which does not require $Kz\in\mathcal Z_H$. So
\eqref{eq:sparse-alternating:S5}, \eqref{eq:sparse-alternating:S3} and the
bounds on $K$ and $E$ give
$\|E^2z\|_\infty\le40p_*^{-6}\epsilon\|z\|_\infty\le\|z\|_\infty/2$, as
$\epsilon\le\delta_0$. For $j\ge0$, define $z_j:=(I+E)(E^2)^jz\in\mathcal Z_H$, so
that $\|z_j\|_\infty\le(1+6p_*^{-3})2^{-j}\|z\|_\infty$. Since $T(I+E)=I-E^2$, we
have $\sum_{j=0}^NTz_j=z-(E^2)^{N+1}z\to z$. For $Q\in\vec{\mathcal C}_4(H)$,
define $t(Q):=\sum_{j\ge0}t_{z_j}(Q)$. The coefficient bound for $T$ gives
\begin{equation*}
 \sum_{Q:\,e\in E(Q)}|t(Q)|
 \le4p_*^{-3}\sum_{j\ge0}\|z_j\|_\infty
 \le8p_*^{-3}(1+6p_*^{-3})\|z\|_\infty=C\|z\|_\infty,
\end{equation*}
so these series converge absolutely. As $\vec{\mathcal C}_4(H)$ is finite,
$\sum_Qt(Q)\delta_Q=\sum_{j\ge0}Tz_j=z$, which proves the lemma.
\end{proof}

\section{Random completion subgraphs with prescribed hubs}\label{sec:four:completion-samples}

A class with $M$ prescribed factors is assigned a $2M$-regular spanning
subgraph of a dense graph $P$, which itself need not have degree $2M$. We
therefore define random completion subgraphs for $P$ and a prescribed hub set $U$
without requiring $P$ to be $2|U|$-regular.
Propositions~\ref{prop:completion:ordinary-construction}
and~\ref{prop:completion:marked-construction} use the sampling estimates for
these subgraphs.

Let $V,U$ be finite disjoint sets, let $P$ be a simple graph on $V$, let
$\pi$ be a permutation of $V$, and let $d\ge2$ be an integer. We use the
$\pi$-distance of Definition~\ref{def:new:permutation-intervals}. The wheel
candidates used for completion have $(3d,\pi)$-separated rim vertices.

\subsection{Ordinary completion hosts and random completion subgraphs}

\begin{definition}[Ordinary completion host]\label{gls:ordinary-completion-host}
\label{def:completion:ordinary-host}
An \emph{ordinary completion host} is $\mathcal Q=(V,U,R,H)$,
where $R$ is a graph on $V$ with
$E(R)\subseteq\{xy\in E(P):\operatorname{dist}_\pi(x,y)>3d\}$
and $H$ is bipartite on $V,U$.
\end{definition}

For an integer
$r\ge3$ and an ordinary completion host $\mathcal Q$, and for every $v\in V$, let
\begin{equation*}
 b(v):=d_R(v)-2d_H(v).
\end{equation*}
When we need to indicate the ordinary completion host, we add it as a subscript, as in $b_{\mathcal Q}$.
The ordinary completion host $\mathcal Q$ is $r$-wheel-divisible (Section~\ref{gls:ordinary-wheel-divisibility}) when $b(v)=0$ for every $v\in V$ and
$r\mid d_H(u)$ for every $u\in U$. Deleting an ordinary $r$-wheel lowers $d_R$
by $2$ and $d_H$ by $1$ at each rim vertex, and $d_H$ by $r$ at the hub, so it
preserves $r$-wheel-divisibility.

\begin{definition}[Ordinary random completion subgraph]\label{gls:ordinary-completion-sample}
\label{def:ordinary-local-reference}
Let $P$ be a graph on $V$, let $U$ be disjoint from $V$, let $d\ge2$ be an integer,
and let $\pi$ be a permutation of $V$ with $L_\pi>10d$.
Let $0<\varrho\le1$, $0<s\le1/100$ and $a_u,b_u\ge0$ satisfy
\begin{equation}
 a_u\le1/8,\qquad
 s+b_u\le\overline q(u):=1-(1+1/d)a_u\quad(u\in U).
 \label{eq:completion:ordinary-pair-feasibility}
\end{equation}
Let the activation variables $A_{u,a}$, start-color variables $G_{u,a}$
and label-color variables $B_{u,x}$ have the joint law of
Definition~\ref{def:four:local-interval-law}, with interval color $2$,
label colors $\mathrm o_1,\mathrm o_2$, and parameters
$q_2(u):=a_u$, $s_{\mathrm o_1}(u):=s$, $s_{\mathrm o_2}(u):=b_u$.
At each $u$, the family $(A_{u,a},G_{u,a})_{a\in V}$ determines the family
$\mathcal X_u^2$ of intervals of color $2$. Using $\sigma_{\mathcal X}$ from \eqref{eq:interval:assignment},
define the bipartite graph $H$ on $(V,U)$ by
\begin{equation*}
 E(H):=\{xu:\sigma_{\mathcal X}(xu)=\mathrm o_1\}
       =\{xu:x\in\overline X_u,\ B_{u,x}=\mathrm o_1\}.
\end{equation*}
Let $R$ be obtained by sampling the edges of $P$ independently with
probability $\varrho s$, independently of $(A_{u,a}),(G_{u,a}),(B_{u,x})$,
and retaining precisely those sampled edges $xy$ with $\operatorname{dist}_\pi(x,y)>3d$.
We call $\mathcal B:=(R,H)$ the \emph{ordinary random completion subgraph}
with parameters $\varrho,s,d,(a_u),(b_u)$. Neither $R$ nor $H$ has edge types.
\end{definition}
Clearly $(V,U,R,H)$ is an ordinary completion host.

\subsection{Marked completion hosts and random completion subgraphs}

\begin{definition}[Marked completion host]\label{gls:marked-completion-host}
\label{def:completion:marked-host}
Here, $\pi$ is a permutation of $V$. Let
\begin{equation*}
\begin{split}
 \mathfrak E^{\rm mark}
 &:=\{(x,y,j):x,y\in V,\ j\in\{0,K\},\
       \operatorname{dist}_\pi(x,y)>3d,\ \operatorname{phys}(x,y,j)\in E(P)\}\\
 &\qquad\mathbin{\dot\cup}\{(v,u,j):v\in V,\ u\in U,\ j\in\{0,K\}\}.
\end{split}
\end{equation*}
Here, as in \eqref{eq:physical:image-map}, $\operatorname{phys}(x,y,0)=\{x,y\}$ and
$\operatorname{phys}(x,y,K)=\{x,\pi(y)\}$.
For $A\subseteq V$ and $B\subseteq U$, let
\begin{equation*}
 \mathfrak E^{\rm mark}(A,B)
 :=\mathfrak E^{\rm mark}\cap
 ((A\times A\times\{0,K\})\mathbin{\dot\cup}(A\times B\times\{0,K\})).
\end{equation*}

A \emph{marked completion host} is a tuple
$\mathcal Q=(V,U,R^0,R^K,H^0,H^K)$, where $R^0,R^K$ are digraphs
on $V$ and $H^0,H^K$ are bipartite on $V,U$, satisfying
\begin{equation*}
 (x,y,j)\in\mathfrak E^{\rm mark}\quad(x\to y\in E(R^j)),\qquad
 (v,u,j)\in\mathfrak E^{\rm mark}\quad(vu\in E(H^j))
 \quad(j\in\{0,K\}).
\end{equation*}
Moreover,
$E(H^0)\cap E(H^K)=\varnothing$ and
\begin{equation}
 N_{H^0}(u)\cap\pi(N_{H^K}(u))=\varnothing\quad(u\in U).
 \label{eq:completion:successor-disjointness}
\end{equation}
Let $R:=R^0\mathbin{\dot\cup} R^K$ and $H:=H^0\mathbin{\dot\cup} H^K$, retaining types.

\end{definition}

For an integer $c\ge3$ and a marked completion host $\mathcal Q$, let $a^+,a^-,a^K,a^{\rm hub}$ be
the four balance differences of $\mathcal Q$ in Definition~\ref{def:marked-wheel-divisibility}.
When we need to indicate the marked completion host, we add it as a subscript, as in $a_{\mathcal Q}^+$ and
$a_{\mathcal Q}^{\rm hub}$.
Thus the marked completion host $\mathcal Q$ is marked
$c$-wheel-divisible exactly when $a^+=a^-=a^K=a^{\rm hub}=0$. For a marked wheel $W=W(C,u)$
with auxiliary rim $C=(v_0,\ldots,v_{c-1},v_0)$ and marked arc
$v_{c-1}\to v_0$, its rim and spoke graphs satisfy, for $v\in V$ and
$u'\in U$,
\begin{equation*}
\begin{aligned}
 d_{R_W}^+(v)=d_{R_W}^-(v)=d_{H_W}(v)
    &=\ind_{\{v\in V(C)\}},\\
 d_{R_W^K}^-(v)=d_{H_W^K}(v)&=\ind_{\{v=v_0\}},\\
 d_{H_W^0}(u')=(c-1)d_{H_W^K}(u')
    &=(c-1)\ind_{\{u'=u\}}.
\end{aligned}
\end{equation*}
So deleting an edge-disjoint family of marked wheels preserves the four balance
differences $a^+,a^-,a^K,a^{\rm hub}$, and hence marked $c$-wheel-divisibility.

\begin{definition}[Marked random completion subgraph]\label{gls:marked-completion-sample}
\label{def:completion:marked-sample}
Let $P$ be a graph on $V$, let $U$ be disjoint from $V$, let $d\ge2$ be an integer,
and let $\pi$ be a permutation of $V$ with $L_\pi>10d$.
Let $c\ge8$ be an integer, $0<\varrho\le1$, $0<s\le1/100$, and let
\begin{equation}
 t:=\frac{s}{c-1},\qquad p:=\frac{\varrho s}{2},\qquad
 p_K:=\frac{\varrho t}{2}.
 \label{eq:family:marked-probabilities}
\end{equation}
Let $a_u,b_u\ge0$ satisfy
\begin{equation}
 t+a_u\le1/8,\qquad
 s+b_u\le\overline q(u):=1-(1+1/d)(t+a_u)\quad(u\in U).
 \label{eq:completion:pair-feasibility}
\end{equation}
Let the activation variables $A_{u,a}$, start-color variables $G_{u,a}$
and label-color variables $B_{u,x}$ have the joint law of
Definition~\ref{def:four:local-interval-law}, with interval colors $1,2$,
label colors $\mathrm o_1,\mathrm o_2$, and parameters
$q_1(u):=t$, $q_2(u):=a_u$, $s_{\mathrm o_1}(u):=s$, $s_{\mathrm o_2}(u):=b_u$.
At each $u$, the family $(A_{u,a},G_{u,a})_{a\in V}$ determines the interval families
$\mathcal X_u^1$ and $\mathcal X_u^2$ of colors $1$ and $2$, respectively. Using $\sigma_{\mathcal X}$ from
\eqref{eq:interval:assignment}, define the spoke graphs by
\begin{equation*}
 E(H^0):=\{xu:\sigma_{\mathcal X}(xu)=\mathrm o_1\},\qquad
 E(H^K):=\{xu:\sigma_{\mathcal X}(xu)=1\}.
\end{equation*}

Let $(C_e)_{e\in E(P)}$ be mutually independent and independent of
the variables $(A_{u,a}),(G_{u,a}),(B_{u,x})$ defining
$\sigma_{\mathcal X}$.
For\phantomsection\label{gls:marked-completion-sample:states} a physical edge $e=\{x,y\}$ and $j\in\{0,K\}$, write $\mathsf{state}_j(x\to y)$
for the state that assigns the direction from $x$ to $y$ and the type $j$ to $e$.
Each of $\mathsf{state}_0(x\to y)$ and $\mathsf{state}_0(y\to x)$ has
probability $p$, and each of $\mathsf{state}_K(x\to y)$ and $\mathsf{state}_K(y\to x)$ has probability $p_K$.
The remaining probability is assigned to $\bot$.
Subject to the distance conditions below, $\mathsf{state}_j(x\to y)$ gives the arc
$(x\to y,0)$ if $j=0$ and $(x\to\pi^{-1}(y),K)$ if $j=K$. Thus
\begin{equation*}
\begin{aligned}
 E(R^0)&:=\{x\to y:xy\in E(P),\ C_{xy}=\mathsf{state}_0(x\to y),\
                         \operatorname{dist}_\pi(x,y)>3d\},\\
 E(R^K)&:=\{x\to z:x\pi(z)\in E(P),\ C_{x\pi(z)}=\mathsf{state}_K(x\to\pi(z)),\
                         \operatorname{dist}_\pi(x,z)>3d\}.
\end{aligned}
\end{equation*}
We call $\mathcal B:=(R^0,R^K,H^0,H^K)$ the
\emph{marked random completion subgraph} with parameters
$c,\varrho,s,d,(a_u),(b_u)$.
\end{definition}
The tuple $(V,U,R^0,R^K,H^0,H^K)$ is a physically injective marked
completion host, since each edge of $P$ has one state and each spoke one value
of $\sigma_{\mathcal X}$. For~\eqref{eq:completion:successor-disjointness},
note that if $\sigma_{\mathcal X}(xu)=1$, then $\pi(x)$ lies in the same
interval of color $1$ or is its terminal successor, which lies in no interval at $u$.
So~\eqref{eq:interval:assignment} gives $\sigma_{\mathcal X}(\pi(x)u)\in\{1,\bot\}$.

\subsection{Auxiliary and physical degrees}
\label{subsec:pr:representations}

Throughout this subsection, $V^{\rm amb}$ and $U$ are disjoint finite sets,
$V\subseteq V^{\rm amb}$, and $\pi$ is a permutation of $V^{\rm amb}$.
For\phantomsection\label{gls:auxiliary-and-physical-incidence-degrees} a set $D$ of typed arcs on $V$ and typed spokes between $V,U$,
let $d_{\rm aux}(z;D)$ count incidences at $z$ at the auxiliary
endpoints, and let $d_{\rm phys}(z;D)$ count incidences at their
physical images. Each element of $D$ is counted separately, also when several have the same physical image.
Both functions are defined on $V^{\rm amb}\cup U$. Moreover,
$d_{\rm aux}(z;D)=0$ for every $z\in V^{\rm amb}\setminus V$.
With maxima over $z\in V^{\rm amb}\cup U$, let
\begin{equation*}
 \Delta_{\rm aux}(D):=\max_z d_{\rm aux}(z;D),\qquad
 \Delta_{\rm phys}(D):=\max_z d_{\rm phys}(z;D),\qquad
 \Delta_*(D):=\max\{\Delta_{\rm aux}(D),\Delta_{\rm phys}(D)\}.
\end{equation*}
For every $v\in V^{\rm amb}$,
\begin{equation}
 d_{\rm aux}(v;D)\le d_{\rm phys}(v;D)+d_{\rm phys}(\pi(v);D),
 \qquad
 d_{\rm phys}(v;D)\le d_{\rm aux}(v;D)+d_{\rm aux}(\pi^{-1}(v);D).
 \label{eq:physical:degree-comparison}
\end{equation}
Indeed, a marked arc $x\to y$ has auxiliary endpoints $x,y$ and physical
endpoints $x,\pi(y)$, while type-$0$ arcs and spokes of either type have the
same auxiliary and physical endpoints. In particular the two incidence counts
agree at every $u\in U$, and $\Delta_*(D)$ is at most both
$2\Delta_{\rm phys}(D)$ and $2\Delta_{\rm aux}(D)$.

For\phantomsection\label{gls:auxiliary-and-physical-incidence-degrees:difference} typed extended graphs $\mathcal Q=(R^0,R^K,H^0,H^K)$ and
$\widetilde{\mathcal Q}=(\widetilde R^0,\widetilde R^K,
\widetilde H^0,\widetilde H^K)$ on the same $(V,U,\pi)$,
with the same ambient set $V^{\rm amb}$, symmetric differences are taken between
the sets of typed arcs and of typed spokes. Let
\begin{equation*}
 D:=(E(R^0)\triangle E(\widetilde R^0))\mathbin{\dot\cup}
 (E(R^K)\triangle E(\widetilde R^K))\mathbin{\dot\cup}
 (E(H^0)\triangle E(\widetilde H^0))\mathbin{\dot\cup}
 (E(H^K)\triangle E(\widetilde H^K)).
\end{equation*}
This union retains types and directions. Changing an arc's type or
direction counts as one deletion and one insertion.
For ordinary extended graphs $(V,U,R,H)$ and
$(V,U,\widetilde R,\widetilde H)$, let
$D:=(E(R)\triangle E(\widetilde R))\mathbin{\dot\cup}
(E(H)\triangle E(\widetilde H))$. The two incidence counts agree. In both cases
we also write $\mathcal Q\triangle\widetilde{\mathcal Q}$ for $D$.

\subsection{Restrictions and edge changes in completion hosts}
\label{subsec:completion:restrictions}

For a completion host $\mathcal Q$ and $A\subseteq V$, $B\subseteq U$, the
induced extended subgraph $\mathcal Q[A\cup B]$ is that of
Section~\ref{sec:notation:wheels}, or of
Definition~\ref{gls:typed-extended-subgraph-and-restriction} in the marked
case, so physical images are computed with the ambient permutation $\pi$. We
use $\pi|_A$ only when $\pi(A)=A$.

For an extended graph
$\mathcal Q$, $\Delta_*(\mathcal Q)$ means $\Delta_*(E(\mathcal Q))$. To compare
$\mathcal Q$ and $\widetilde{\mathcal Q}$, we apply the incidence degrees $d_{\rm aux},d_{\rm phys}$
and $\Delta_*$ of Section~\ref{subsec:pr:representations} to
$\mathcal Q\triangle\widetilde{\mathcal Q}$.

For $\pi$-invariant $A\subseteq V$ and $B\subseteq U$, the spoke assignments
on $A\times B$ are restrictions of the original assignments, using the same
activation, start-color and label-color variables at the pairs $(u,z)\in B\times A$. Indeed, by Lemma~\ref{lem:interval:raw-law}, for $x\in A$ the
variables that determine $\sigma_{\mathcal X}(xu)$ are indexed by
$\pi^i(x)\in A$, $-2d\le i\le d$. By
Lemma~\ref{lem:interval:raw-law} and~\eqref{eq:interval:assignment}, every
$v\in V$ and $u\in U$ satisfy $\Pr(vu\in E(H))=s$ in the ordinary
random completion subgraph, and $\Pr(vu\in E(H^0))=s$ and
$\Pr(vu\in E(H^K))=t$ in the marked one.

For $M:=|U|$ and $D_0:=2M/\varrho$, the sampling probabilities satisfy
$(\varrho s)D_0=2Ms$, $pD_0=Ms$ and $p_KD_0=Mt$. By
\eqref{eq:completion:ordinary-pair-feasibility}
and~\eqref{eq:completion:pair-feasibility},
$\overline q(u)\ge1-\tfrac32\cdot\tfrac18=13/16$ in both cases, and
by~\eqref{eq:family:marked-probabilities} we have $2p+2p_K=\varrho(s+t)\le2s\le1$, so all probabilities above are valid.

Fix $\varrho_*\in(0,1]$ and $s_*\in(0,1/100]$, and let
$\varrho\in[\varrho_*,1]$ and $s\in[s_*,1/100]$. We use the following
lower bounds on the sampling probabilities and their products:
\begin{equation*}
\begin{gathered}
 \varrho s\ge\varrho_*s_*,\quad s\ge s_*,\quad
 p\ge\varrho_*s_*/2,\quad p_K\ge\varrho_*s_*/(2(c-1)),\\
 t\ge s_*/(c-1),\qquad s^2/(c-1)\ge s_*^2/(c-1).
\end{gathered}
\end{equation*}
The six quantities on the left depend only on $\varrho,s,c$. In particular, they involve neither $a_u,b_u$ nor
$\Pr(\sigma_{\mathcal X}(vu)=\bot)$, which may be zero in the ordinary random completion subgraph. The ordinary and
marked sampling estimates in
Lemmas~\ref{lem:completion:ordinary-reference},
\ref{lem:completion:marked-reference} and
Section~\ref{subsec:completion:marked-sampling} use these lower bounds. Their
conclusions hold for each fixed choice of the arrays $(a_u,b_u)$
satisfying~\eqref{eq:completion:ordinary-pair-feasibility}
or~\eqref{eq:completion:pair-feasibility}, with constants uniform over those
arrays. Each vertex is within $\pi$-distance $3d$ of at most $6d+1$ vertices,
so excluding the vertices within $\pi$-distance $3d$ of $h$ fixed vertices
removes at most $(6d+1)h$ vertices. The required order thresholds and the concentration
constants may therefore depend on $d$.

By Definitions~\ref{def:ordinary-local-reference}
and~\ref{def:completion:marked-sample}, the spoke assignments
$\sigma_{\mathcal X}(vu)$ are independent of the Bernoulli rim-edge choices in
the ordinary random completion subgraph and of $(C_e)_{e\in E(P)}$ in the
marked one. Fix
$u\in U$ and $T\subseteq V$ with $|T|=h$, without requiring separation
between the vertices of $T$. Let
$A_0:=\bigcup_{x\in T}\{\pi^{-j}(x):0\le j\le d\}$. If $A_{u,a}=0$ for every
$a\in A_0$ and $B_{u,x}=\mathrm o_1$ for every $x\in T$, then no extended
interval at $u$ contains a vertex of $T$, and
$\sigma_{\mathcal X}(xu)=\mathrm o_1$ for all $x\in T$. Since
$|A_0|\le h(d+1)$, $\Pr(B_{u,x}=\mathrm o_1)=s/\overline q(u)\ge s_*$, and
these variables are independent,
\begin{equation*}
 \Pr\bigl(\sigma_{\mathcal X}(xu)=\mathrm o_1\text{ for all }x\in T\bigr)
 \ge\left(1-\frac1{2d+1}\right)^{h(d+1)}s_*^h
 \ge e^{-3h/2}s_*^h,
\end{equation*}
where the last step uses $(1+1/(2d))^{d+1}\le e^{(d+1)/(2d)}\le e^{3/2}$. For
disjoint sets $T_0,T_K$ whose union is $(3d,\pi)$-separated,
Lemma~\ref{lem:interval:raw-law} gives, in the marked random completion subgraph,
\begin{equation*}
 \Pr\bigl(\sigma_{\mathcal X}(xu)=\mathrm o_1\ (x\in T_0),\
           \sigma_{\mathcal X}(xu)=1\ (x\in T_K)\bigr)
 =s^{|T_0|}t^{|T_K|}.
\end{equation*}
These two estimates are uniform over the arrays $(a_u,b_u)_{u\in U}$
satisfying~\eqref{eq:completion:ordinary-pair-feasibility}
or~\eqref{eq:completion:pair-feasibility}, and in $d$.

\section{Weighted subgraph estimates}\label{sec:four:subgraph-estimates}

We bound how much a weighted subgraph count changes when edges are altered
(Lemma~\ref{lem:pr:weighted-count-change}) and, as needed for concentration,
when one independent sampling input changes
(Lemma~\ref{lem:pr:wi-interactions}). Lemma~\ref{lem:pr:wheel-codegrees}
bounds the total weight of the candidate wheels containing two distinct
physical edges, each a rim edge or a spoke.

\begin{lemma}
\label{lem:pr:weighted-count-change}
Let $\mathcal Q,\mathcal Q'$ be ordinary extended graphs on the same
sets $V,U$, or typed extended graphs on $(V,U,\pi)$ with the same
ambient set $V^{\rm amb}$ and permutation $\pi$.
Let $a>0$, $B_Z\ge0$, and let $f,J\ge1$ and $q\ge0$ be integers.
Let $S\subseteq V\cup U$, let $X:=\{x_1,\ldots,x_f\}$ be disjoint
from $V\cup U$, and let $T$ be a simple graph on $S\cup X$ with
$E(T[S])=\varnothing$ and $|E(T)|\le q$.
For $1\le j\le f$, let $A_j\subseteq V\cup U$ be a set of permitted
images of $x_j$, with $|A_j|\le2a$ and
$\bigl|\bigcup_{j=1}^f A_j\bigr|\le3a$.
For a finite index set $\mathcal I$, let
$\varphi_\alpha:S\cup X\to V\cup U$, $\alpha\in\mathcal I$, be maps
fixing $S$ pointwise and satisfying $\varphi_\alpha(x_j)\in A_j$
for every $j$. Each tuple $(v_1,\ldots,v_f)$ occurs as
$(\varphi_\alpha(x_1),\ldots,\varphi_\alpha(x_f))$
for at most $J$ indices $\alpha$.

For each $\alpha$, let $F_\alpha$ be a fixed set of edges or typed arcs and
spokes, and let $0\le w_\alpha\le B_Za^{-f}$ be a fixed coefficient.
Writing $\partial e$ for the unordered pair of auxiliary endpoints
of $e$, assume
\begin{equation*}
 \partial e\in
 \bigl\{\{\varphi_\alpha(x),\varphi_\alpha(y)\}:xy\in E(T)\bigr\}
 \quad(e\in F_\alpha).
\end{equation*}
Let
\begin{equation*}
 Z(\mathcal R):=\sum_{\alpha\in\mathcal I}w_\alpha
       \prod_{e\in F_\alpha}\ind_{\{e\in E(\mathcal R)\}}
       \quad(\mathcal R=\mathcal Q,\mathcal Q'),\qquad
 D:=(E(\mathcal Q)\triangle E(\mathcal Q'))\cap
       \bigcup_{\alpha\in\mathcal I}F_\alpha.
\end{equation*}
If $u_{\rm ch}\ge0$ and $\Delta_*(D)\le u_{\rm ch}$, then
\begin{equation}
 |Z(\mathcal Q')-Z(\mathcal Q)|
 \le K_{\rm prod}(f,q,J,B_Z)\frac{u_{\rm ch}}a,\qquad
 K_{\rm prod}(f,q,J,B_Z):=2^{f+3}JqB_Z.
 \label{eq:incidence:normalized-change}
\end{equation}
\end{lemma}
\begin{proof}
Each product in $Z$ is $0$ or $1$ and is unchanged when
$F_\alpha\cap D=\varnothing$, so
$|Z(\mathcal Q')-Z(\mathcal Q)|
\le\sum_{\alpha:F_\alpha\cap D\ne\varnothing}w_\alpha$.
For $xy\in E(T)$, let $\mathcal I_{xy}$ be the set of $\alpha\in\mathcal I$
such that some $e\in F_\alpha\cap D$ satisfies
$\partial e=\{\varphi_\alpha(x),\varphi_\alpha(y)\}$. By the assumption on
$\partial e$, each $\alpha$ with $F_\alpha\cap D\ne\varnothing$ lies in some
$\mathcal I_{xy}$. Since $E(T[S])=\varnothing$, each edge of $T$ has an
endpoint in $X$.

If $x\in S$ and $y\in X$, then $\varphi_\alpha(x)=x$, and
$d_{\rm aux}(x;D)\le\Delta_*(D)\le u_{\rm ch}$ leaves at most $u_{\rm ch}$
elements of $D$ at $x$. Each of them determines $\varphi_\alpha(y)$, the
other $f-1$ entries of $(\varphi_\alpha(x_1),\ldots,\varphi_\alpha(x_f))$
have at most $(2a)^{f-1}$ choices, and each such tuple occurs for at most $J$
indices. Hence
$|\mathcal I_{xy}|\le2Ju_{\rm ch}(2a)^{f-1}$.
If $x,y\in X$, at most $3au_{\rm ch}$ elements of $D$ have both auxiliary
endpoints in $\bigcup_jA_j$. Assigning the auxiliary endpoints of each of them to
$x,y$ in either order and choosing the other $f-2$ entries gives
$|\mathcal I_{xy}|\le6Jau_{\rm ch}(2a)^{f-2}$.
These counts include all directions and types.
Multiplying by $B_Za^{-f}$ and summing over the at most $q$ edges
of $T$ proves \eqref{eq:incidence:normalized-change}.
\end{proof}

The next lemma bounds the change in a weighted count of possibly dependent
indicators when one independent sampling coordinate changes, for use in the
bounded-differences inequality (Theorem~\ref{thm:prelim:bounded-differences}).
It uses that each contributing indicator depends on few coordinates and that
changing one coordinate changes few contributing indicators.

\begin{lemma}\label{lem:pr:wi-interactions}
Let $C,B\ge1$ and $a\ge1$. Let $E,J$ be finite,
let $\mathcal T$ be a finite indexed family of subsets of $E$, and
let $w_T\ge0$ for $T\in\mathcal T$. We define
\begin{equation*}
 \mathscr Z(\mathbf u):=\sum_{T\in\mathcal T}w_T\prod_{f\in T}u_f
       \quad(\mathbf u\in\{0,1\}^E),\qquad b(f):=\sum_{T\ni f}w_T.
\end{equation*}
Let coordinates $\xi_j\in\Xi_j$, $j\in J$,
determine indicators $I_f:\prod_{j\in J}\Xi_j\to\{0,1\}$,
and let $Z(\mathbf z):=\mathscr Z((I_f(\mathbf z))_{f\in E})$.
Suppose $E_1\mathbin{\dot\cup} E_2=\{f:b(f)>0\}$ satisfies
\begin{equation*}
 |E_1|\le Ca,\quad b(f)\le C/a\ (f\in E_1),\qquad
 |E_2|\le Ca^2,\quad b(f)\le C/a^2\ (f\in E_2).
\end{equation*}
Assume that each $I_f$ with $b(f)>0$ depends on at most $B$ coordinates.
Whenever $\mathbf z,\mathbf z'\in\prod_{j\in J}\Xi_j$ differ in just
one coordinate, at most $B$ indices $f$ with $b(f)>0$ satisfy
$I_f(\mathbf z)\ne I_f(\mathbf z')$.

Then there are $c_j\ge0$, $j\in J$, such that
\begin{equation*}
 \sum_{j\in J}c_j^2\le2C^3B^3/a,\qquad
 |Z(\mathbf z)-Z(\mathbf z')|\le c_j
 \quad\text{if }z_i=z_i'\text{ for every }i\ne j.
\end{equation*}
\end{lemma}

The proof is given in Appendix~\ref{app:proof:lem-pr-wi-interactions}.

\paragraph{Physical edge sets of candidate wheels.}
Let\phantomsection\label{gls:candidate-wheel-indices-and-physical-incidence-sets} $P$ be a graph on $V$, let $U$ be disjoint from $V$, and let
$\pi$ be a permutation of $V$. Let
$E_V:=E(P)$ and $E_{VU}:=\{\{v,u\}:v\in V,\ u\in U\}$.
A candidate index is $i=(0,w,r,\mathbf x)$ with integer $r\ge3$
and $\mathbf x\in V^r$, or $i=(K,w,c,\mathbf x)$ with integer
$c\ge4$ and $\mathbf x\in V^c$. In both cases $w\in U$ and the
entries of $\mathbf x$ are distinct. Let $q_i:=r$ in the first case
and $q_i:=c$ in the second, and let $\tau_i\in\{0,K\}$ be the
first entry of $i$. Write $\mathbf x=(x_0,\ldots,x_{q_i-1})$ and
let $x_{q_i}:=x_0$. We define
\begin{equation}
 \vec e_{i,h}:=
 \begin{cases}
 (x_{q_i-1},\pi(x_0)),&\tau_i=K,\ h=q_i-1,\\
 (x_h,x_{h+1}),&\text{otherwise},
 \end{cases}
 \qquad
 t_{i,h}:=\begin{cases}K,&\tau_i=K,\ h=q_i-1,\\0,&\text{otherwise}.
 \end{cases}
 \label{eq:mixed:ordered-physical-map}
\end{equation}
We consider only tuples for which the underlying unordered edges
$e_{i,h}$ are distinct members of $E(P)$. Let
\begin{equation}
 E_V(i):=\{e_{i,h}:0\le h<q_i\},\qquad
 E_U(i):=\{\{x_h,w\}:0\le h<q_i\},\qquad
 \iota(i):=E_V(i)\cup E_U(i).
 \label{eq:mixed:physical-incidence}
\end{equation}
The type, hub, length and ordered rim tuple distinguish candidate indices, even when their physical edge sets coincide.

\begin{lemma}
\label{lem:pr:wheel-codegrees}
Let $P$ be a graph on $V$, let $U$ be disjoint from $V$, and let
$\pi$ be a permutation of $V$. Let $n:=|V|\ge1$ and assume $|U|\le n$.
Let $\mathcal I$ be a set of candidate indices $(0,w,r,\mathbf x)$ and $(K,w,c,\mathbf x)$
with rim edges $e_{i,h}$ and edge sets $\iota(i)$ as in
\eqref{eq:mixed:ordered-physical-map}--\eqref{eq:mixed:physical-incidence}.
Each tuple has distinct entries, and its rim edges are distinct members of $E(P)$.
Suppose $q_i$ belongs to a fixed finite set $\mathcal L$ and
$0\le\Omega(i)\le A_{q_i}n^{1-q_i}$ for $i\in\mathcal I$.
There is a constant $K_{\rm cd}$, depending only on
$\mathcal L$ and $(A_q)_{q\in\mathcal L}$, such that
\begin{equation}
 \sum_{\substack{i\in\mathcal I\\ e,f\in\iota(i)}}\Omega(i)
 \le K_{\rm cd}/n
 \qquad(e,f\in E_V\mathbin{\dot\cup} E_{VU},\ e\ne f).
 \label{eq:preparation:wheel-codegrees}
\end{equation}
\end{lemma}
\begin{proof}
Fix distinct $e,f\in E_V\mathbin{\dot\cup} E_{VU}$, a length $q\in\mathcal L$, a type
$\tau\in\{0,K\}$, positions of $e$ and $f$ in a candidate of this length and
type, and an orientation of each of them that is a rim edge. Each of $e,f$
has at most $2q$ choices of position and orientation.
By \eqref{eq:mixed:ordered-physical-map}, a rim edge oriented from $y$ to $z$
at position $h$ determines two entries of the tuple, namely $y,z$ when
$t_{i,h}=0$, and $y,\pi^{-1}(z)$ when $t_{i,h}=K$. Inconsistent assignments
give no candidates. Two rim edges at distinct positions determine at least
three entries, which leaves at most $n^{q-3}$ choices of the other entries and
at most $|U|\le n$ choices of the hub. A rim edge and a spoke determine the
hub and at least two entries. Two spokes with different hubs lie in no common
candidate, and two spokes with the same hub determine the hub and two
entries. So in each case at most $n^{q-2}$ candidates remain, and their
coefficients sum to at most $n^{q-2}\max\{A_q,0\}n^{1-q}=\max\{A_q,0\}/n$. Summing over
$q\in\mathcal L$, the two types and the at most $(2q)^2$ choices of positions
and orientations proves \eqref{eq:preparation:wheel-codegrees} with
$K_{\rm cd}:=8\sum_{q\in\mathcal L}q^2\max\{A_q,0\}$.
\end{proof}

\section{Fractional ordinary wheel decompositions}
\label{sec:four:relative-weights}

Let\phantomsection\label{gls:ordinary-wheel-packings-and-decompositions:fractional} $r\ge3$ and let $\mathcal G=(V,U,R,H)$ be an extended graph.
Identifying $W(C,u)$ with $(C,u)$, we define
\begin{equation*}
\mathcal W_r(\mathcal G) := \{(C,u):C\in\mathcal C_r(R),\ u\in U,\ V(C)\subseteq N_H(u)\}.
\end{equation*}
A~\emph{fractional $r$-wheel decomposition} of $\mathcal G$ is a function
$\omega:\mathcal W_r(\mathcal G)\to\mathbb R_{\ge0}$ satisfying
\begin{equation*}
 \sum_{\substack{W\in\mathcal W_r(\mathcal G)\\e\in E(W)}}\omega(W)=1
 \qquad(e\in E(R)\mathbin{\dot\cup} E(H)).
\end{equation*}

We give conditions under which an ordinary $r$-wheel weighting can be
corrected to give load one on every rim edge and every spoke. The proof
first corrects the rim loads with signed cycle weightings that have load one
at a single edge and zero elsewhere (Lemma~\ref{lem:four:edge-isolator}). It
then corrects the spoke loads with the spoke-load transfer configurations of
Section~\ref{sec:ordinary:transfer-configurations}. These configurations play the role of
the gadgets in the third author's thesis~\cite[Section~2.3]{Oviedo2024Thesis},
but they are combined and applied differently, and the thesis assumes much
stronger conditions on the spoke graph: each vertex must be adjacent to at
least a $(1-\varepsilon)$-proportion of the opposite part, for a suitably
small $\varepsilon>0$. Here each
kind of load is corrected by one averaged correction, and
Theorem~\ref{thm:pr:ordinary-wheel-weights} assumes $d_R=2d_H$ and lower
bounds on configuration counts.
Lemma~\ref{lem:completion:ordinary-reference} bounds the potential loads and
configuration counts
\eqref{eq:loads:ordinary-potential-seed}--\eqref{eq:loads:ordinary-potential-transfers}
in the ordinary random completion subgraph of Definition~\ref{def:ordinary-local-reference}, and Lemma~\ref{lem:completion:ordinary-wheel-changes} bounds
how they change when edges change. Related local corrections of fractional weights, with
quantitative bounds on individual coefficients, were developed by Barber,
K\"uhn, Lo, Montgomery and Osthus~\cite[Section~5]{BKLMO2017Fractional}.

\begin{lemma}
\label{lem:four:edge-isolator}
Let $r\ge3$ and $\alpha>0$. There exists $m_0=m_0(r,\alpha)$ such that
the following holds for every integer $m\ge m_0$.
Let $B$ be a graph on $m$ vertices with
$\delta(B)\ge(\delta_{C_r}+\alpha)m$, and let $e\in E(B)$.
Then there is $I_{B,e}:\mathcal C_r(B)\to\mathbb R$ such that
\begin{equation*}
\sum_{C\ni f}I_{B,e}(C)=\ind_{\{f=e\}}\quad(f\in E(B)),\qquad
|I_{B,e}(C)|\le1\quad(C\in\mathcal C_r(B)),
\end{equation*}
and
\begin{equation*}
\sum_{C\ni v}I_{B,e}(C)=\tfrac12\ind_{\{v\in e\}}\quad(v\in V(B)).
\end{equation*}
\end{lemma}
\begin{proof}
If $\delta_{C_r}+\alpha>1$, then no graph $B$ on $m\ge1$ vertices satisfies
$\delta(B)\ge(\delta_{C_r}+\alpha)m$, and we set $m_0:=1$. Otherwise
$\delta_{C_r}^*+\alpha/4<1$, as $\delta_{C_r}^*\le\delta_{C_r}$ by
Theorem~\ref{thm:four:cycle-fractional-threshold}. As $\delta_{C_r}^*$ is the
infimum of the $d\in[0,1]$ with the property in its definition, and this
property is preserved when $d$ increases, it holds for
$d=\delta_{C_r}^*+\alpha/4$. With $\varepsilon=\alpha/4$, it gives $n_*$ such
that every graph $G$ on at least $n_*$ vertices with
$\delta(G)\ge(\delta_{C_r}^*+\alpha/2)|V(G)|$ has a fractional
$C_r$-decomposition. Set $m_0:=\max\{n_*,\lceil2/\alpha\rceil\}$. For
$m\ge m_0$, we then have
$\delta(B)\ge\delta(B-e)\ge\delta(B)-1\ge(\delta_{C_r}^*+\alpha)m-1\ge(\delta_{C_r}^*+\alpha/2)m$,
as $\alpha m/2\ge1$, so $B$ and $B-e$ have fractional $C_r$-decompositions
$\lambda_B$ and $\lambda_{B-e}$. We extend
$\lambda_{B-e}$ by zero to the copies of $C_r$ in $B$ that contain $e$, and
let $I_{B,e}:=\lambda_B-\lambda_{B-e}$. Subtracting the two decompositions
gives $\sum_{C\ni f}I_{B,e}(C)=\ind_{\{f=e\}}$ for $f\in E(B)$. Their
coefficients lie in $[0,1]$, since each is at most the load one at an edge of
its cycle, so $|I_{B,e}(C)|\le1$. Finally,
$2\sum_{C\ni v}I_{B,e}(C)=\sum_{f\ni v}\sum_{C\ni f}I_{B,e}(C)=\ind_{\{v\in e\}}$,
since each cycle through $v$ has two edges at $v$.
\end{proof}

\subsection{A criterion for correcting rim and spoke loads}

Let $r\ge3$, $k\ge r+2$ and $\vartheta,\alpha>0$. Let $P,F$
be graphs on $V$, let $U$ be disjoint from $V$, let
$R\subseteq P-E(F)$, and let $H$ be a bipartite
graph with parts $V,U$.
Let\phantomsection\label{gls:ordinary-rim-and-spoke-load-operators} $n:=|V|$. For a signed weighting $\psi$ of a family of ordinary $r$-wheels of
$(V,U,R,H)$, extended by zero to the other wheels, we define
its rim and spoke load vectors by
\begin{equation*}
 (\mathcal L_R\psi)(e):=\sum_{W:e\in E(W)}\psi(W)\quad(e\in E(R)),\qquad
 (\mathcal L_H\psi)(e):=\sum_{W:e\in E(W)}\psi(W)\quad(e\in E(H)).
\end{equation*}
We use two families of configurations.
\paragraph{Rim-load correction configurations.}
Under the hypotheses of Theorem~\ref{thm:pr:ordinary-wheel-weights}, the
first family supplies graphs $P[S]$ for which
Lemma~\ref{lem:four:edge-isolator} gives a signed weighting
$I_{P[S],e}$ with load $1$ at $e$ and load $0$ at every other edge of $P[S]$.
For\phantomsection\label{gls:rim-load-correction-configurations} $e=xy\in E(R)$ and $u\in N_H(x)\cap N_H(y)$, let
$\mathcal S(e,u)$ consist of the $k$-sets $S$ independent in $F$ such that
\begin{equation}
 \{x,y\}\subseteq S\subseteq N_H(u),\qquad
 P[S]\subseteq R,\qquad \delta(P[S])\ge(\vartheta+\alpha/4)k.
\label{eq:ordinary:isolator-sets}
\end{equation}
\paragraph{Configurations for transferring spoke load.}\label{sec:ordinary:transfer-configurations}
The second family transfers spoke load from $vu'$ to $vu$ while
leaving every rim load unchanged.
For\phantomsection\label{gls:spoke-load-transfer-configurations} $v\in V$ and distinct $u,u'\in N_H(v)$, let
$\mathcal T(v,u,u')$ consist of the following labeled configurations,
whose edges in $R$ lie in $R[N_H(u)\cap N_H(u')]$. Each configuration specifies an $r$-cycle $C$
with a starting vertex and a direction of traversal. For each $x\in V(C)$ it
also specifies a path $P_x$ on $r-1$ vertices, listed from one end to the
other, such that $vP_xv$ and $xP_xx$ are cycles of $R$.
The sets $V(C)$ and $V(P_x)$, $x\in V(C)$, are pairwise disjoint
and avoid $v$. Their union has size $r+r(r-1)=r^2$, and together
with $v$ it is independent in $F$.
All these vertices are adjacent in $H$ to both $u$ and $u'$.
For each choice of the undirected cycle and paths, the count includes the
$2r$ traversals of $C$ and the two orders of each $P_x$.
The edges of a configuration are the $r$ edges of $C$, the edges of the
cycles $vP_xv$ and $xP_xx$ for $x\in V(C)$, the spokes joining each vertex of
$V(C)\cup\bigcup_{x\in V(C)}V(P_x)$ to $u$ and to $u'$, and the root spokes
$vu$ and $vu'$. These are $r^2+3r$ edges of $R$ and $2r^2+2$ spokes.

\begin{theorem}
\label{thm:pr:ordinary-wheel-weights}
Let $r\ge3$, $\vartheta\ge\delta_{C_r}$,
$\alpha,\gamma>0$ and $B_{\omega}>1$, and let $k\ge\max\{r+2,m_0(r,\alpha/4)\}$ be an integer,
where $m_0$ is from Lemma~\ref{lem:four:edge-isolator}.
There exists $\eta_0>0$ such that the following holds for every integer
$n\ge1$. Let $V,U$ be disjoint sets with $|V|=n$,
and let $P,F$ be graphs
on $V$, and let $R\subseteq P-E(F)$ and $H\subseteq V\times U$.

Let $\mathcal S(xy,u),\mathcal T(v,u,u')$ be the families of
\eqref{eq:ordinary:isolator-sets} and Section~\ref{sec:ordinary:transfer-configurations}. Assume
\begin{equation*}
 d_R(v)=2d_H(v)\quad(v\in V),
\end{equation*}
\begin{equation*}
 \sum_{u\in N_H(x)\cap N_H(y)}|\mathcal S(xy,u)|
       \ge\gamma n^{k-1}\quad(xy\in E(R)),
\end{equation*}
\begin{equation}
 |\mathcal T(v,u,u')|\ge\gamma n^{r^2}
 \quad(v\in V,\ u\ne u'\in N_H(v)).
 \label{eq:family:OF.A22}
\end{equation}

Let $0\le\eta\le\eta_0$, let
$\mathcal W:=\{(C,u)\in\mathcal W_r((V,U,R,H)):
 V(C)\text{ is independent in }F\}$, and let
$\omega_0:\mathcal W\to\mathbb R_{\ge0}$ satisfy
\begin{equation*}
B_{\omega}^{-1}n^{1-r}\le\omega_0(W)\le B_{\omega}n^{1-r}\quad(W\in\mathcal W),\qquad
\sum_{W\ni e}\omega_0(W)=1\pm \eta
\quad(e\in E(R)\mathbin{\dot\cup} E(H)).
\end{equation*}

Then there is $\omega:\mathcal W\to\mathbb R_{\ge0}$ with
\begin{equation*}
\sum_{W\ni e}\omega(W)=1\quad(e\in E(R)\mathbin{\dot\cup} E(H)),\qquad
\frac{n^{1-r}}{2B_{\omega}}\le\omega(W)\le2B_{\omega} n^{1-r}\quad(W\in\mathcal W).
\end{equation*}
\end{theorem}
\begin{proof}
Set $K_1:=1/(2\gamma)$, $K_2:=1/\gamma$, $K_3:=r^2/\gamma$,
$K_4:=2(r+1)/\gamma$, $K_5:=1+K_1$, $K_6:=2(r+1)K_4K_5$ and
$\eta_0:=1/(2B_{\omega}(K_3+K_6))$.
Let $z_R:=1-\mathcal L_R\omega_0$, so $|z_R(e)|\le\eta$ for $e\in E(R)$.
We first construct signed weightings $T_e$ of $\mathcal W$, $e\in E(R)$, with
$\mathcal L_RT_e=\mathbf1_e$. For $e=xy\in E(R)$, set
$N_e:=\sum_{u\in N_H(x)\cap N_H(y)}|\mathcal S(e,u)|$,
so $N_e\ge\gamma n^{k-1}$. For each $S\in\mathcal S(e,u)$,
Lemma~\ref{lem:four:edge-isolator}, with $P[S]$, $k$ and $\alpha/4$ playing
the roles of $B$, $m$ and $\alpha$, gives a signed cycle weighting
$I_{P[S],e}$, since $k\ge m_0(r,\alpha/4)$ and
$\delta(P[S])\ge(\vartheta+\alpha/4)k\ge(\delta_{C_r}+\alpha/4)k$. Its lift to the hub $u$
assigns $I_{P[S],e}(C)$ to $W(C,u)$ for $C\in\mathcal C_r(P[S])$, and zero to
every other wheel. Since $P[S]\subseteq R$, $S\subseteq N_H(u)$ and
$S$ is independent in $F$, these wheels belong to $\mathcal W$. Let $T_e$ be the sum
of these lifts over all pairs $(u,S)$, divided by $N_e$. Each lift has rim
load $\mathbf1_e$, so $\mathcal L_RT_e=\mathbf1_e$. At a spoke $vu$, the load
of the lift to $u$ is the sum of $I_{P[S],e}(C)$ over the cycles $C$ through
$v$, so Lemma~\ref{lem:four:edge-isolator} gives
$(\mathcal L_HT_e)(vu)=\mathbf1_{\{v\in\{x,y\}\}}|\mathcal S(e,u)|/(2N_e)$,
where $\mathcal S(e,u):=\varnothing$ if $u\notin N_H(x)\cap N_H(y)$.
Since $|\mathcal S(e,u)|\le n^{k-2}$, this load is zero for
$v\notin\{x,y\}$ and at most $K_1/n$ otherwise.

For a wheel $W$ with rim vertex set $S_W$, a contributing pair $(u,S)$ has
$u$ equal to the hub of $W$ and $S\supseteq S_W\cup\{x,y\}$. Since $k\ge r+2$,
there are at most $n^{k-|S_W\cup\{x,y\}|}$ such sets $S$. As
$|I_{P[S],e}(C)|\le1$, division by $N_e$ gives
\begin{equation}
 |T_e(W)|\le K_2n^{1-|S_W\cup\{x,y\}|}.
 \label{eq:family:OF.A19}
\end{equation}
Let $\Psi_R:=\sum_{e\in E(R)}z_R(e)T_e$. Its load on each $e\in E(R)$ is
$z_R(e)$. For fixed $S_W$, the edges with two, one or zero endpoints in $S_W$
number at most $\binom r2$, $rn$ and $n^2/2$, respectively. As
$\binom r2+r+1/2\le r^2$, summing \eqref{eq:family:OF.A19} over these three
sets of edges gives
\begin{equation}
 |\Psi_R(W)|\le K_3\eta n^{1-r}.
 \label{eq:family:OF.A20}
\end{equation}
Only the at most $n$ edges at $v$ contribute to the load on the spoke $vu$,
each by at most $K_1\eta/n$, so
\begin{equation}
 \|\mathcal L_H\Psi_R\|_\infty\le K_1\eta.
 \label{eq:family:OF.A21}
\end{equation}

\paragraph{Transferring spoke load between hubs.}
Fix $v$ and distinct $u,u'\in N_H(v)$. Lifting one cycle to $u$ and $u'$
with opposite signs would move spoke load at each of its vertices, so we lift
a combination $J_v$ of cycles in which this cancels except at $v$. By
\eqref{eq:family:OF.A22}, the family $\mathcal T(v,u,u')$ is nonempty. For
each of its configurations, let
\begin{equation*}
 J_v:=\frac1r\left[
 \mathbf1_C+\sum_{x\in V(C)}
 \bigl(\mathbf1_{vP_xv}-\mathbf1_{xP_xx}\bigr)
 \right].
\end{equation*}
The vector whose coordinate at $y$ is the sum of $J_v(C')$ over the cycles
$C'$ through $y$ is
$\frac1r[\sum_{x\in V(C)}\mathbf1_x+\sum_{x\in V(C)}(\mathbf1_v-\mathbf1_x)]=\mathbf1_v$,
since each vertex of $P_x$ lies on both $vP_xv$ and $xP_xx$.
We assign the weights $J_v(C')$ and $-J_v(C')$ to $W(C',u)$ and $W(C',u')$,
respectively, for every cycle $C'$ in the support of $J_v$, and we denote the
average of these signed wheel weightings over $\mathcal T(v,u,u')$ by
$T_{v,u,u'}$. Every wheel in this average belongs to $\mathcal W$. The lift
to $u$ has load $\mathbf1_{\{y=v\}}$ on each spoke $yu$, the lift to $u'$ has
load $-\mathbf1_{\{y=v\}}$ on each spoke $yu'$, and the two lifts have
opposite loads on each edge of $R$. Hence
\begin{equation}
 \mathcal L_R T_{v,u,u'}=0,
 \quad
 \mathcal L_H T_{v,u,u'}=\mathbf1_{vu}-\mathbf1_{vu'}.
 \label{eq:family:OF.A25}
\end{equation}
Figure~\ref{fig:ordinary:spoke-load-transfer} illustrates the construction.
\begin{figure}[htbp]
\centering
\begin{tikzpicture}[x=1cm,y=1cm,font=\small,
 dot/.style={circle,fill=black,inner sep=1.5pt},
 hub/.style={rectangle,fill=black,inner sep=1.8pt},
 positive/.style={blue!65!black,thick},
 negative/.style={red!70!black,thick,dashed},
 common/.style={black!55,thick},
 tag/.style={fill=white,inner sep=1.5pt}]
\node at (3,3.35) {(a) Terms defining $J_v$};
\node at (10.2,3.35) {(b) Opposite lifts at two hubs};

\coordinate (x1) at (1.8,2.15);
\coordinate (x2) at (4.2,2.15);
\coordinate (x3) at (3,.95);
\draw[positive] (x1)--(x2)--(x3)--cycle;
\foreach \q in {x1,x2,x3} {\node[dot] at (\q) {};}
\node[above left] at (x1) {$x_1$};
\node[above right] at (x2) {$x_2$};
\node[below] at (x3) {$x_3$};
\node at (3,2.65) {$C$};
\node[blue!65!black] at (3,1.75) {$+1$};

\coordinate (v) at (1,-1.05);
\coordinate (x) at (5,-1.05);
\coordinate (p) at (3,.05);
\coordinate (q) at (3,-2.15);
\draw[positive] (p)--(v)--(q);
\draw[negative] (p)--(x)--(q);
\draw[common] (p)--node[tag] {$P_{x_1}$} (q);
\foreach \z in {v,x,p,q} {\node[dot] at (\z) {};}
\node[left] at (v) {$v$};\node[right] at (x) {$x_1$};
\node[blue!65!black] at (1.95,-1.05) {$+1$};
\node[red!70!black] at (4.05,-1.05) {$-1$};
\node[font=\scriptsize] at (3,-2.65)
 {$\mathbf1_{vP_{x_1}v}-\mathbf1_{x_1P_{x_1}x_1}$};
\node at (3,-3.4)
 {$\displaystyle\sum_{C'\ni z}J_v(C')=\mathbf1_{\{z=v\}}$};

\foreach \shift/\hubname/\sign in {1.5/u/1,-1.5/{u'}/-1} {
\begin{scope}[shift={(0,\shift)}]
 \coordinate (a) at (8,.8);
 \coordinate (b) at (8,0);
 \coordinate (c) at (8,-.8);
 \coordinate (h) at (11.5,0);
 \draw[common] (a)--(b)--(c);
 \draw[common] (c) .. controls (6.9,-.8) and (6.9,.8) .. (a);
 \ifnum\sign=1
  \foreach \z in {a,b,c} {\draw[positive] (\z)--(h);}
  \node[blue!65!black] at (10,1.15) {Weight $J_v(C')$};
 \else
  \foreach \z in {a,b,c} {\draw[negative] (\z)--(h);}
  \node[red!70!black] at (10,1.15) {Weight $-J_v(C')$};
 \fi
 \foreach \z in {a,b,c} {\node[dot] at (\z) {};}
 \node[hub,label=right:$\hubname$] at (h) {};
 \node at (7.4,0) {$C'$};
\end{scope}
}
\node[font=\scriptsize] at (10,-2.9)
 {After summing over $C'\in\operatorname{supp}J_v$:};
\node[font=\scriptsize] at (10,-3.35) {Rim-load vector: $0$};
\node[font=\scriptsize] at (10,-3.8)
 {Spoke-load vector: $\mathbf1_{vu}-\mathbf1_{vu'}$};
\end{tikzpicture}
\caption{Constructing $J_v$ and lifting it with opposite signs to two hubs,
illustrated with $r=3$. Panel (a) shows $C$ and one of the
three cycle differences, before multiplication by $1/r$.}
\label{fig:ordinary:spoke-load-transfer}
\end{figure}
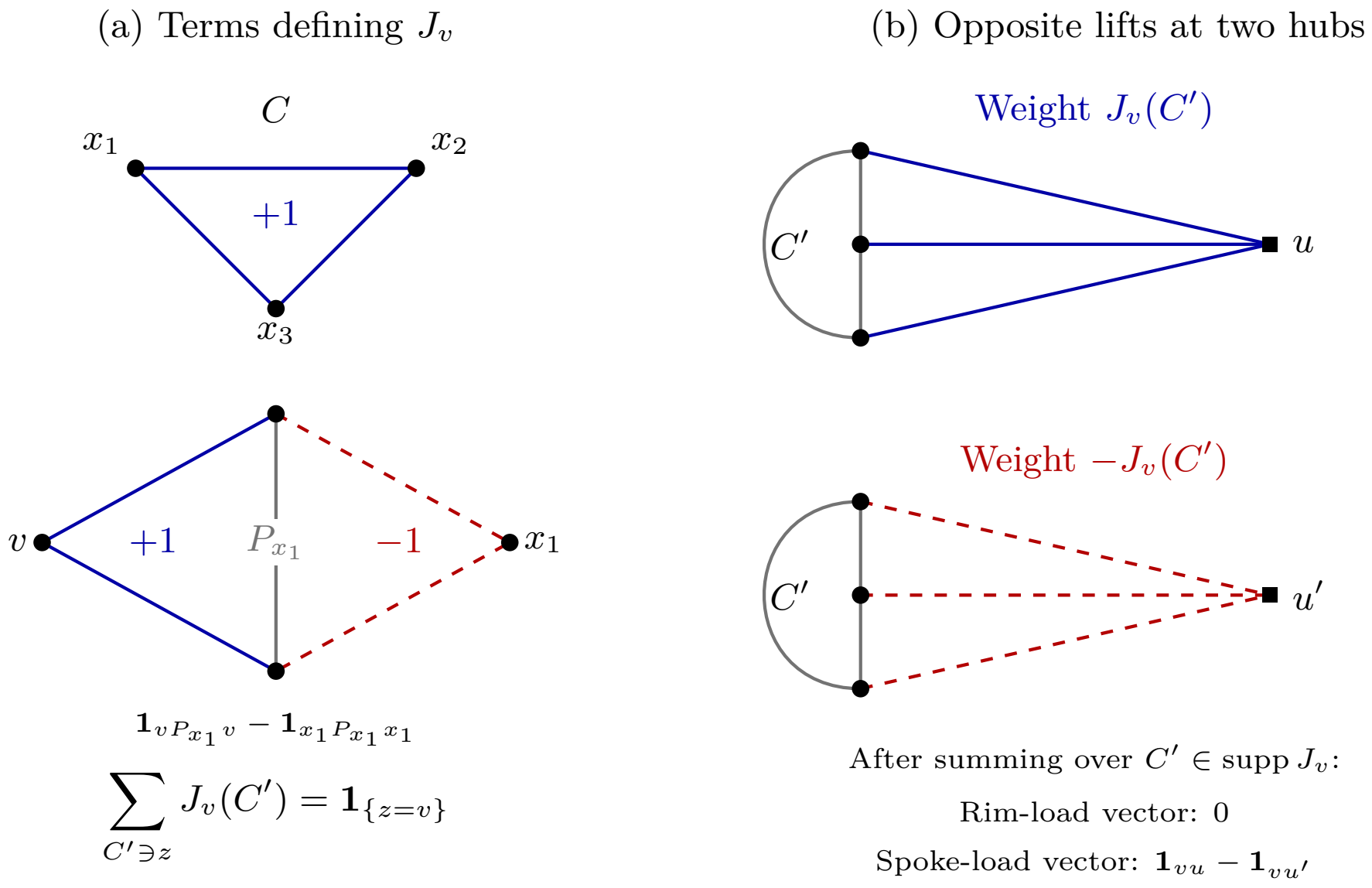

For a wheel $W=W(C_W,h)$, the coefficient $T_{v,u,u'}(W)$ is zero unless
$h\in\{u,u'\}$. In that case, only the configurations that have $C_W$ among
their cycles $C$, $xP_xx$ and $vP_xv$ contribute to $T_{v,u,u'}(W)$, and we
count these. If $v\in V(C_W)$, then $C_W=vP_xv$
for some $x\in V(C)$. This fixes $P_x$ up to its two orders, and with the $r$
positions of $x$ on $C$ and the other $r^2-r+1$ vertices of
$V(C)\cup\bigcup_{y\in V(C)}V(P_y)$ it leaves at most $2rn^{r^2-r+1}$
configurations. If $v\notin V(C_W)$, then $C_W=C$, in one of $2r$ traversals,
or $C_W=xP_xx$, with $r$ choices of $x$, two orders of $P_x$ and $r$ positions
of $x$ on $C$. Either way $C_W$ fixes $r$ of these $r^2$ vertices, which
leaves at most $(2r+2r^2)n^{r^2-r}$ configurations. Each configuration
contributes at most $1/r$ in absolute value. As
$2/\gamma\le K_4=(2r+2r^2)/(r\gamma)$, division by
$|\mathcal T(v,u,u')|\ge\gamma n^{r^2}$ gives
\begin{equation}
 |T_{v,u,u'}(W)|\le K_4
 \left(\mathbf1_{\{v\in V(C_W)\}}n^{1-r}+n^{-r}\right).
 \label{eq:family:OF.A26}
\end{equation}

\paragraph{Correcting edge loads on $H$.}
Let $z_H(vu):=1-\mathcal L_H(\omega_0+\Psi_R)(vu)$ for $vu\in E(H)$. The
initial error bound and \eqref{eq:family:OF.A21} give
$\|z_H\|_\infty\le K_5\eta$. Every edge of $R$ has load one
under $\omega_0+\Psi_R$, and every wheel with $v$ on its rim has two rim edges and one spoke at
$v$. So double counting at $v$ and $d_R(v)=2d_H(v)$ give
\begin{equation}
 \sum_{u\in N_H(v)}z_H(vu)
 =d_H(v)-\frac12d_R(v)=0.
 \label{eq:family:OF.A27}
\end{equation}
Write $s_v:=d_H(v)$, and define
\begin{equation*}
\Psi_H:=\sum_{v\in V:\,s_v>0}\frac1{s_v}
 \sum_{\substack{u,u'\in N_H(v)\\u\ne u'}}
 z_H(vu)T_{v,u,u'}.
\end{equation*}
By \eqref{eq:family:OF.A25}, the load of $\Psi_H$ on each edge of $R$ is zero.
At $vh\in E(H)$, \eqref{eq:family:OF.A25} and \eqref{eq:family:OF.A27} give
\begin{equation*}
\mathcal L_H\Psi_H(vh)
 =\frac{(s_v-1)z_H(vh)-\sum_{u\ne h}z_H(vu)}{s_v}
 =z_H(vh).
\end{equation*}
Fix $W=W(C_W,h)$. For each $v$, at most $2s_v$ ordered pairs $(u,u')$ with
$h\in\{u,u'\}$ contribute to $\Psi_H(W)$. By $\|z_H\|_\infty\le K_5\eta$,
\eqref{eq:family:OF.A26} and $|V(C_W)|=r$, we obtain
\begin{equation}
 |\Psi_H(W)|\le 2K_4K_5\eta
 \sum_{v\in V}\left(\mathbf1_{\{v\in V(C_W)\}}n^{1-r}+n^{-r}\right)
 \le K_6\eta n^{1-r}.
 \label{eq:family:OF.A30}
\end{equation}
Set $\omega:=\omega_0+\Psi_R+\Psi_H$. Its rim and spoke loads are exactly
one. As $(K_3+K_6)\eta\le(K_3+K_6)\eta_0=1/(2B_{\omega})$,
\eqref{eq:family:OF.A20} and \eqref{eq:family:OF.A30} show that the
correction changes each coefficient by at most $n^{1-r}/(2B_{\omega})$, which
gives the two coefficient bounds, since $B_\omega>1$.
\end{proof}

\subsection{Potential wheel loads and configuration counts}
Let\phantomsection\label{gls:potential-ordinary-wheel-loads-and-configuration-counts} $r,k$ be integers with $r\ge3$ and $k\ge r+2$, and let
$\vartheta,\alpha>0$. Let $V,U$ be disjoint finite sets with $n:=|V|>0$, let $P,F$
be graphs on $V$, and let $R\subseteq P-E(F)$ and
$H\subseteq V\times U$. Let $\mathcal W_r(P;F)\subseteq\mathcal W_r((V,U,P,V\times U))$ be the family of ordinary $r$-wheels
in $(P,V\times U)$ whose rim vertex sets are independent in
$F$, and let $w_0:\mathcal W_r(P;F)\to\mathbb R_{\ge0}$.
The graphs $P,F$, the sets $V,U$, the family $\mathcal W_r(P;F)$
and the function $w_0$ remain fixed when $R,H$ change.
For $e\in E(P-E(F))\cup(V\times U)$, the potential load at $e$ is the sum of $w_0(W)$ over the wheels $W\in\mathcal W_r(P;F)$ containing $e$ whose other edges all belong to $E(R)\cup E(H)$. The root edge $e$ itself may be absent. Thus
\begin{equation}\label{eq:loads:ordinary-potential-seed}
    \widehat L_e(R,H;w_0):=\sum_{\substack{W\in\mathcal W_r(P;F)\\e\in E(W)}} w_0(W)\ind_{\{E(W)\setminus\{e\}\subseteq E(R)\cup E(H)\}}.
\end{equation}
When $w_0$ is fixed, we write $\widehat L_e(R,H):=\widehat L_e(R,H;w_0)$.
For\phantomsection\label{gls:rim-load-correction-configurations:parent} $e=xy\in E(P-E(F))$, let $\mathcal S_P(e)$ consist
of the sets $S\in\binom Vk$ such that
\begin{align*}
    \{x,y\}\subseteq S,\qquad S\text{ is independent in }F,\qquad \delta(P[S])\ge(\vartheta+\alpha/4)k.
\end{align*}
We\phantomsection\label{gls:potential-ordinary-wheel-loads-and-configuration-counts:rim-count} define
\begin{equation}\label{eq:loads:ordinary-potential-isolators}
    \widehat I_e(R,H):=n^{-(k-1)}\sum_{u\in U}\sum_{S\in\mathcal S_P(e)} \ind_{\{E(P[S])\setminus\{e\}\subseteq E(R)\}} \prod_{z\in S}\ind_{\{zu\in E(H)\}}.
\end{equation}
Let\phantomsection\label{gls:spoke-load-transfer-configurations:parent}\label{gls:potential-ordinary-wheel-loads-and-configuration-counts:transfer-count} $\mathcal T_P(v;u,u')$ be the family $\mathcal T(v,u,u')$ of
Section~\ref{sec:ordinary:transfer-configurations} with $P-E(F)$ and $V\times U$ playing the roles of $R$ and $H$.
Each configuration includes its two root spokes $vu,vu'$. Let
\begin{equation}\label{eq:loads:ordinary-potential-transfers}
    \widehat T_{v,u,u'}(R,H):=n^{-r^2} \sum_{\Upsilon\in\mathcal T_P(v;u,u')} \ind_{\{\Upsilon-\{vu,vu'\}\subseteq(R,H)\}} \quad(v\in V,\ u\ne u'\in U).
\end{equation}
We write $\widehat L_e$, $\widehat I_e$ and $\widehat T_{v,u,u'}$ when $R,H$ are fixed.
If $e\in E(R)\cup E(H)$, then $\widehat L_e(R,H)$ is the sum of $w_0(W)$ over
the wheels $W\in\mathcal W_r(P;F)$ with $e\in E(W)\subseteq E(R)\cup E(H)$.
If $e=xy\in E(R)$, then
$\widehat I_e(R,H)=n^{1-k}\sum_{u\in N_H(x)\cap N_H(y)}|\mathcal S(e,u)|$,
since a pair $(u,S)$ with $S\in\mathcal S_P(e)$ is counted exactly when
$P[S]\subseteq R$ and $S\subseteq N_H(u)$, and then $x,y\in S\subseteq N_H(u)$.
If $vu,vu'\in E(H)$, then
$\widehat T_{v,u,u'}(R,H)=n^{-r^2}|\mathcal T(v,u,u')|$.
\begin{lemma}
\label{lem:completion:ordinary-wheel-changes}
Let $r\ge3$ and $k\ge r+2$ be integers, and let $B_{\omega}>0$. There is
$C_{\rm stab}=C_{\rm stab}(r,k,B_{\omega})$ such that the following holds.
Let $\vartheta,\alpha>0$, let $P,F$ be graphs on $V$,
let $U$ be disjoint from $V$, and
suppose $n=|V|>0$ and $|U|\le2n$.
Let $w_0:\mathcal W_r(P;F)\to[0,B_{\omega}n^{1-r}]$.
Let $\mathcal Q=(R,H)$ and $\widetilde{\mathcal Q}=(\widetilde R,\widetilde H)$
be extended subgraphs of $(P-E(F),V\times U)$.
If $t\ge0$ and $\Delta_*(\mathcal Q\triangle\widetilde{\mathcal Q})\le t$, then
\begin{align*}
    |\widehat L_e(\widetilde R,\widetilde H;w_0)-\widehat L_e(R,H;w_0)| &\le C_{\rm stab}t/n &&\bigl(e\in E(P-E(F))\cup(V\times U)\bigr),\\
    |\widehat I_e(\widetilde R,\widetilde H)-\widehat I_e(R,H)| &\le C_{\rm stab}t/n &&\bigl(e\in E(P-E(F))\bigr),\\
    |\widehat T_{v,u,u'}(\widetilde R,\widetilde H)-\widehat T_{v,u,u'}(R,H)| &\le C_{\rm stab}t/n &&\bigl(v\in V,\ u\ne u'\in U\bigr).
\end{align*}
\end{lemma}
\begin{proof}
We apply Lemma~\ref{lem:pr:weighted-count-change} to each of the three sums,
with $n$ and $t$ playing the roles of $a$ and $u_{\rm ch}$, and with
$f,q,J,B_Z$ as in the following table.
\begin{equation*}
\begin{array}{c|c|c|c|c}
 \text{function}&f&q&J&B_Z\\\hline
 \widehat L_e&r-1&2r-1&1&B_{\omega}\\
 \widehat I_e&k-1&\binom{k}{2}-1+k&1&1\\
 \widehat T_{v,u,u'}&r^2&3r^2+3r&1&1
\end{array}
\end{equation*}
Its set $D$ lies in $\mathcal Q\triangle\widetilde{\mathcal Q}$, so
$\Delta_*(D)\le t$. The families determined by $P,F$ and the
coefficients, which include the normalizing powers of $n$, are the same for
$\mathcal Q$ and $\widetilde{\mathcal Q}$, and the coefficients are at most
$B_Zn^{-f}$. The roots are the endpoints of $e$ for $\widehat L_e$ and
$\widehat I_e$, and $v,u,u'$ for $\widehat T_{v,u,u'}$. The free vertices
are listed as follows. For a rim edge $e=xy$, the hub and then the other rim
vertices along the cycle from $y$ away from $x$. For a spoke $e=xu$, the
other rim vertices along the cycle from $x$, starting with the rim neighbor of
$x$ that comes first in a fixed order on $V$. For $\widehat I_{xy}$, the hub
$u$ and then the vertices of $S\setminus\{x,y\}$ in a fixed order on $V$. For
$\widehat T_{v,u,u'}$, the vertices of $C$ in traversal order and then, for
each $x$ in that order, the vertices of $P_x$ from its first endpoint. In each
case the tuple of free vertices determines the term, so $J=1$.
The required edges are the other $2r-1$ edges of the wheel,
$(E(P[S])\setminus\{xy\})\cup\{zu:z\in S\}$, and the edges of the
configuration other than $vu,vu'$, respectively. Every required edge has a
free endpoint, and at most $q$ pairs of roots and free vertices can carry one.
Each free vertex ranges over $V$ or over $U$, so $|A_j|\le2n$ and
$|\bigcup_jA_j|\le3n$, as $|U|\le2n$. Since $K_{\rm prod}$ is increasing in
each argument, we may take $C_{\rm stab}:=K_{\rm prod}(\max\{r^2,k-1\},
\max\{3r^2+3r,\tbinom{k}{2}-1+k\},1,\max\{1,B_{\omega}\})$.
\end{proof}

\paragraph{Counts and loads after edge deletion.}
In the setting of Lemma~\ref{lem:completion:ordinary-wheel-changes}, let
$J_R\subseteq R$ and $J_H\subseteq H$ satisfy $\Delta(J_R\cup J_H)\le tn$, and
let $R^-:=R-J_R$ and $H^-:=H-J_H$. Let $w_0$ be a nonnegative weighting of the
wheels of $\mathcal W_r(P;F)$ contained in $(R,H)$, with
$w_0(W)\le B_{\omega}n^{1-r}$, extended by zero to $\mathcal W_r(P;F)$. We write
$\mathcal S_{(R,H)}(e,u)$ and $\mathcal T_{(R,H)}(v,u,u')$ for $\mathcal S(e,u)$
and $\mathcal T(v,u,u')$ evaluated in $(R,H)$, with $P,F$ fixed. For the roots in \eqref{eq:packing:ordinary-deletion}, which survive in
$(R^-,H^-)$, the identities following
\eqref{eq:loads:ordinary-potential-transfers} give the sum over hubs for
$e=xy$ as $n^{k-1}\widehat I_{xy}$ and the count for $v,u,u'$ as
$n^{r^2}\widehat T_{v,u,u'}$, in both $(R,H)$ and $(R^-,H^-)$. So Lemma~\ref{lem:completion:ordinary-wheel-changes}, with its constant
$C_{\rm stab}=C_{\rm stab}(r,k,B_{\omega})$ and with $tn$ playing the role of
$t$, and monotonicity give
\begin{equation}
\begin{aligned}
0\le{}&\sum_{u\in N_H(x)\cap N_H(y)}|\mathcal S_{(R,H)}(xy,u)|
 -\sum_{u\in N_{H^-}(x)\cap N_{H^-}(y)}|\mathcal S_{(R^-,H^-)}(xy,u)|
 \le C_{\rm stab}tn^{k-1}\ (xy\in E(R^-)),\\
0\le{}&|\mathcal T_{(R,H)}(v,u,u')|-|\mathcal T_{(R^-,H^-)}(v,u,u')|
 \le C_{\rm stab}tn^{r^2}
 \quad(v\in V,\ u\ne u'\in N_{H^-}(v)),\\
0\le{}&\widehat L_e(R,H;w_0)-\widehat L_e(R^-,H^-;w_0)\le C_{\rm stab}t
 \quad(e\in E(R^-)\mathbin{\dot\cup} E(H^-)).
\end{aligned}
\label{eq:packing:ordinary-deletion}
\end{equation}

\section{Fractional marked \texorpdfstring{$c$}{c}-wheel decompositions with fixed types}\label{sec:four:marked-wheel-weights}

Let\phantomsection\label{gls:typed-wheel-packings-and-decompositions:fractional} $c\ge3$, let $\mathcal Q$ be a typed extended graph,
and let $\mathcal W'$ be a specified subfamily of
$\mathcal W_c^K(\mathcal Q)$ (Definition~\ref{gls:marked-wheels}).
A \emph{fractional marked $c$-wheel decomposition} of $\mathcal Q$
supported on $\mathcal W'$ is a function
$\omega:\mathcal W'\to\mathbb R_{\ge0}$ satisfying
\begin{equation*}
 \sum_{\substack{W\in\mathcal W'\\e\in E_{\rm phys}(W)}}\omega(W)=1
 \qquad(e\in E_{\rm phys}(\mathcal Q)).
\end{equation*}

Under the hypotheses of Theorem~\ref{thm:weights:marked-numerical}, an
initial weighting of the $(b,\pi)$-separated marked $c$-wheels with loads
close to one can be corrected to a fractional marked $c$-wheel decomposition
whose weights remain between positive constant multiples of $n^{1-c}$, where
$n$ is the number of rim vertices. The proof first corrects all rim loads at
once by a scaled difference of two cycle weightings with exactly prescribed
arc loads (Theorem~\ref{thm:capacity:marked-numerical}), distributed over
compatible hubs. Using cycles available at two hubs, it then corrects the
total spoke load of each type at each hub. Finally, common paths let it
change the spoke loads with alternating signs around a $4$-cycle of a single
type, preserving all rim loads. This last adjustment is analogous to the
four-edge corrections of Montgomery~\cite[Lemma~4.3]{Montgomery2017Partite}.

\begin{definition}[Marked cycle and common-path families]\label{gls:compatible-hubs-and-common-marked-cycles}
\label{def:marked:common-paths}
Let $c\ge8$ and $b\ge0$ be integers. Let $V,U$ be disjoint finite sets,
$\pi$ a permutation of $V$, and $\mathcal Q=(R^0,R^K,H^0,H^K)$ a typed extended graph
on $(V,U,\pi)$. Let $R:=R^0\mathbin{\dot\cup} R^K$ and
$H:=H^0\mathbin{\dot\cup} H^K$. By~\eqref{eq:physical:image-map}, the physical edge of an arc $x\to y$ is $\{x,y\}$ for type $0$ and $\{x,\pi(y)\}$ for type $K$.
Let\phantomsection\label{gls:separated-wheel-families} $\mathcal W(\mathcal Q)$ be the family of marked $c$-wheels $W(C,u)$ in $\mathcal Q$
such that $V(C)$ is $(b,\pi)$-separated.

\emph{Compatible hubs.} Let $\mathcal C^K_{c,b}(R)$ consist of the directed $c$-cycles $C$ in $R$ with
exactly one type-$K$ arc, a $(b,\pi)$-separated vertex set and $|\operatorname{phys}(E(C))|=c$.
The compatible hubs of $C\in\mathcal C^K_{c,b}(R)$ form the set $U_C:=\{u\in U:W(C,u)\in\mathcal W(\mathcal Q)\}$.

\emph{Common cycles.}\phantomsection\label{gls:compatible-hubs-and-common-marked-cycles:common-cycles} For $u,u'\in U$, their common marked cycles form the family
$\mathcal C(u,u'):=\{C\in\mathcal C^K_{c,b}(R):u,u'\in U_C\}$.

\emph{Common paths.}\phantomsection\label{gls:common-path-families-for-marked-cycles-two-hubs} Recall from Definition~\ref{gls:marked-wheels} that for a marked directed $c$-cycle $C$ and $v\in V(C)$,
$t_C(v)=K$ if $v$ is the head of the unique type-$K$ arc, and $t_C(v)=0$ otherwise.

For $j\in\{0,K\}$, $v\in V$ and an ordered tuple
$\mathbf z=(z_1,\ldots,z_{c-1})$ of distinct vertices in $V\setminus\{v\}$,
let $C_j(v,\mathbf z)$ be $vz_1\cdots z_{c-1}v$, with unique type-$K$
arc $z_{c-1}\to v$ when $j=K$, and $z_2\to z_3$ when $j=0$.
For distinct $v,v'\in V$, any $u,u'\in U$ and $j\in\{0,K\}$,
let $\mathcal F_j(v,v';u,u')$ consist of the ordered tuples
$\mathbf z=(z_1,\ldots,z_{c-1})$ of distinct vertices in
$V\setminus\{v,v'\}$ satisfying the following conditions, where
$C_1:=C_j(v,\mathbf z)$ and $C_2:=C_j(v',\mathbf z)$.
\begin{enumerate}[label=\textup{(\alph*)}]
\item Both $C_1$ and $C_2$ have their prescribed typed arcs in $R$.
\item For every $i$, both $z_i u$ and $z_i u'$ belong to $E(H^{t_{C_1}(z_i)})$, where $t_{C_1}(z_i)=t_{C_2}(z_i)$ by the choice of the marked arc.
\item $\operatorname{dist}_\pi(z_i,z_k)>b$ for $i\ne k$, and
$\operatorname{dist}_\pi(z_i,v),\operatorname{dist}_\pi(z_i,v')>b$ for every $i$.
\item $|\operatorname{phys}(E(C_\ell))|=c$ for $\ell\in\{1,2\}$.
\end{enumerate}
We\phantomsection\label{gls:common-path-families-for-marked-cycles-two-hubs:rooted} call $C_1$ and $C_2$ the \emph{rooted cycles} of $\mathbf z$.
We call $\mathcal F_j(v,v';u,u')$ the common-path family for marked
cycles with roots $v,v'$, hubs $u,u'$ and root type $j$, where $t_{C_1}(v)=t_{C_2}(v')=j$.
Membership in $\mathcal F_j(v,v';u,u')$ does not require any of the type-$j$ spokes from
$\{v,v'\}$ to $\{u,u'\}$, nor any separation between $v$ and $v'$.
\end{definition}
In Definition~\ref{def:marked:common-paths}, for $C\in\mathcal C^K_{c,b}(R)$ with $U_C\ne\varnothing$, distributing a cycle weight equally over
the wheels $W(C,u)$ with $u\in U_C$ preserves its load on each rim edge.
When $u\ne u'$, for $C\in\mathcal C(u,u')$, the signed weighting supported on $W(C,u)$ and $W(C,u')$,
with respective weights $+1$ and $-1$, has zero load on every rim edge.
Its total spoke loads at $u$ are $c-1$ in type $0$
and $1$ in type $K$, with the opposite totals at $u'$.
The rooted cycles $C_1,C_2$ of a tuple $\mathbf z\in\mathcal F_j(v,v';u,u')$ share the directed path $z_1\cdots z_{c-1}$.
If $u\ne u'$ and $vu,vu',v'u,v'u'\in E(H^j)$, each tuple in this family
gives four wheels in $\mathcal W(\mathcal Q)$, one for each choice of rooted cycle and hub,
since $t_{C_1}(v)=t_{C_2}(v')=j$.

When several such $\mathcal Q$ are compared, we write $U_C(\mathcal Q)$,
$\mathcal C(u,u';\mathcal Q)$ and $\mathcal F_j(v,v';u,u';\mathcal Q)$
for these same sets evaluated in $\mathcal Q$, keeping $c,b,\pi$ fixed.
For a signed weighting $\psi:\mathcal W(\mathcal Q)\to\mathbb R$, we write
\begin{equation*}
L_\psi(e):=\sum_{\substack{W(C,u)\in\mathcal W(\mathcal Q)\\e\in E_{\rm phys}(W(C,u))}}
                  \psi(W(C,u))
 \quad\bigl(e\in E_{\rm phys}(\mathcal Q)\bigr).
\end{equation*}

\Needspace{4\baselineskip}
\begin{definition}[Marked weighting estimates]\label{gls:marked-host-estimates}
Let $V,U$ be disjoint nonempty sets, $|V|=n$, and let $\pi$ be a permutation of $V$.
Let $\mathcal Q=(R^0,R^K,H^0,H^K)$ be a typed extended graph on $(V,U,\pi)$.
Let $R:=R^0\mathbin{\dot\cup} R^K$ and $H:=H^0\mathbin{\dot\cup} H^K$.
Let $c\ge8$, $b\ge1$ and $D_{\rm exc}\ge0$ be integers,
and let $D,p>0$ and $\varsigma_0,\varsigma_K\in(0,1]$.
Let $\mathcal C^K_{c,b}(R)$, $U_C$, $\mathcal C(u,u')$ and
$\mathcal F_j(v,v';u,u')$ be the families of
Definition~\ref{def:marked:common-paths} for these $c,b,\pi,\mathcal Q$.
Let $\varepsilon,\delta\ge0$, $\beta,\tau,h_{\rm cut}>0$ and $0<\delta_{\rm cut}<1/4$.
We say that $(\mathcal Q,(\varsigma_j))$ has
\emph{$(b,\pi)$-separated marked weighting estimates} with target rim degrees
$pD$ and $pD/(c-1)$, errors $(\varepsilon,\delta)$, extension coefficient
$\beta$, two-step neighborhood coefficient $\tau$, cut parameters
$(\delta_{\rm cut},h_{\rm cut})$ and exception bound $D_{\rm exc}$ if the following hold.
\begin{enumerate}[label=\textup{(MH\arabic*)}]
\item\label{item:mw:rim} \emph{Rim degrees and cuts.}
\begin{equation*}
\begin{gathered}
 d^\pm_{R^0}(v)=pD\pm \varepsilon n,\qquad
 d^\pm_{R^K}(v)=pD/(c-1)\pm \varepsilon n\quad(v\in V),\\
 |N^+_{R^0}(x)\cap N^-_{R^0}(y)|\ge\tau n\quad(x\ne y\in V).
\end{gathered}
\end{equation*}
The bipartite representation $D_{R^0}$ of $R^0$ satisfies the
$(\delta_{\rm cut},h_{\rm cut})$ large-cut condition (Definition~\ref{gls:large-cut-condition}).
\item\label{item:mw:extensions} \emph{Compatible hubs, common cycles and common paths.}
\begin{equation*}
 |U_C|\ge\beta n\quad(C\in\mathcal C^K_{c,b}(R)),\qquad
 |\mathcal C(u,u')|\ge\beta n^c\quad(u\ne u'\in U).
\end{equation*}
For $j\in\{0,K\}$, distinct $v,v'\in V$ and distinct $u,u'\in U$,
\begin{equation*}
 vu,vu',v'u,v'u'\in E(H^j)
 \quad\Longrightarrow\quad
 |\mathcal F_j(v,v';u,u')|\ge\beta n^{c-1}.
\end{equation*}
\item\label{item:mw:spokes} \emph{Spoke intersections.}
For $j\in\{0,K\}$ and $S\subseteq U$ with $1\le|S|\le3$,
\begin{equation*}
 \left|\bigcap_{u\in S}N_{H^j}(u)\right|=\varsigma_j^{|S|}n\pm \delta n.
\end{equation*}
For every $j\in\{0,K\}$ and $x\in V$ there is
$E_x^j\subseteq V$, $|E_x^j|\le D_{\rm exc}$,
such that
\begin{equation*}
 |N_{H^j}(x)\cap N_{H^j}(y)|=\varsigma_j^2|U|\pm \delta\varsigma_j^2|U|\quad(y\in V\setminus E_x^j).
\end{equation*}
\end{enumerate}
\end{definition}

In the proof, \ref{item:mw:rim} gives the degree, two-step neighborhood and
cut hypotheses of Theorem~\ref{thm:capacity:marked-numerical}. The three bounds of
\ref{item:mw:extensions} serve the distribution of cycle weights over
compatible hubs, the transfers between hubs through $\mathcal C(u,u')$ and the
alternating corrections through $\mathcal F_j(v,v';u,u')$, respectively.
Condition \ref{item:mw:spokes} gives hypotheses \textup{(i)}--\textup{(iii)} of
Lemma~\ref{lem:four:sparse-alternating}, which reduces the remaining spoke
errors to alternating corrections.

\begin{theorem}
\label{thm:weights:marked-numerical}
Let $\alpha,p_{\rm rim},\beta>0$, $0<p_*\le1$ and $B_{\omega}>1$, with
$p_{\rm rim}<1/2$.
Let $c\ge\max\{8,c_0(\alpha,p_{\rm rim})\}$ be an integer, where $c_0$ is from
Theorem~\ref{thm:capacity:marked-numerical}. There are
$\varepsilon_*,\eta_*,\delta_*>0$ such that for every integer $b\ge1$
there is $n_0\in\mathbb N$ for which the following holds for every
integer $n\ge n_0$ and every $p\in[p_{\rm rim},1/2)$.

Let $\delta_{\rm cut}:=\min\{\alpha/16,p/128\}$ and $h_{\rm cut}:=\alpha p/16$.
Let $\mathcal Q=(R^0,R^K,H^0,H^K)$ be a physically injective typed extended graph on $(V,U,\pi)$
(Definition~\ref{gls:physical-injectivity}),
where $\pi:V\to V$ is a permutation, $|V|=n$ and $U\ne\varnothing$, with disjoint spoke types.
Let $\varsigma_0,\varsigma_K\in[p_*,1]$, $\delta\ge0$, $D_{\rm exc}\in\mathbb Z_{\ge0}$,
and let $R:=R^0\mathbin{\dot\cup} R^K$ and $H:=H^0\mathbin{\dot\cup} H^K$.
As in Definition~\ref{def:marked:common-paths}, let $\mathcal W(\mathcal Q)$ be the family of marked $c$-wheels $W(C,u)$ in $\mathcal Q$
such that $V(C)$ is $(b,\pi)$-separated.
Assume that $(\mathcal Q,(\varsigma_j))$ has the $(b,\pi)$-separated marked
weighting estimates of Definition~\ref{gls:marked-host-estimates} with target rim degrees $pD$ and $pD/(c-1)$ for some
$D\in[n/2,2n]$, errors $(\varepsilon_*,\delta)$, extension coefficient
$\beta$, two-step neighborhood coefficient $\alpha p^2$, cut parameters
$(\delta_{\rm cut},h_{\rm cut})$ and exception bound $D_{\rm exc}$.
Let $\omega_0:\mathcal W(\mathcal Q)\to\mathbb R_{\ge0}$ satisfy
\begin{equation}
\label{eq:marked:initial-weights}
 B_{\omega}^{-1}n^{1-c}\le\omega_0(W(C,u))\le B_{\omega}n^{1-c}
 \quad(W(C,u)\in\mathcal W(\mathcal Q)),\qquad
 L_{\omega_0}(e)=1\pm \eta_*\quad(e\in E_{\rm phys}(\mathcal Q)).
\end{equation}
Suppose also
\begin{equation}
 \delta+D_{\rm exc}/n+1/|U|\le\delta_*,
 \label{eq:marked:spoke-budget}
\end{equation}
and that $\mathcal Q$ is marked $c$-wheel-divisible
(Definition~\ref{def:marked-wheel-divisibility}), that is, for every $v\in V$ and $u\in U$,
\begin{equation}
 d_R^+(v)=d_R^-(v)=d_H(v),\quad d_{R^K}^-(v)=d_{H^K}(v),\quad
 d_{H^0}(u)=(c-1)d_{H^K}(u).
 \label{eq:marked:exact-degrees}
\end{equation}
Then there exists $\omega:\mathcal W(\mathcal Q)\to\mathbb R_{\ge0}$ such that
\begin{equation}
 L_\omega(e)=1\quad(e\in E_{\rm phys}(\mathcal Q)),\qquad
 \frac{n^{1-c}}{2B_{\omega}}\le\omega(W(C,u))\le2B_{\omega} n^{1-c}
                 \quad(W(C,u)\in\mathcal W(\mathcal Q)).
 \label{eq:marked:exact-weights}
\end{equation}
\end{theorem}
\begin{proof}
Let $\varepsilon_{\rm cap}$, $\kappa_{\rm cap}$ and $B_{\rm cap}$ be the
constants $\varepsilon$, $\kappa$ and $B_{\rm cap}$ given by
Theorem~\ref{thm:capacity:marked-numerical} for $\alpha$, $p_{\rm rim}$ and
$c$, and set $\kappa_{\rm w}:=\min\{\kappa_{\rm cap},1\}$. Let $\delta_{\rm alt}$
and $C_{\rm alt}$ be the constants $\delta_0$ and $C$ of
Lemma~\ref{lem:four:sparse-alternating} for $p_*$. Set
$K_1:=2B_{\rm cap}/\kappa_{\rm w}$, $K_2:=K_1/\beta$, $K_3:=cK_2$, $K_4:=1+K_3$,
$K_5:=2cK_4/\beta$, $K_6:=K_4+K_5$, $K_7:=C_{\rm alt}K_6$, $K_8:=4c/\beta$ and
$K_{\rm err}:=K_2+K_5+cK_7K_8$, and set $\varepsilon_*:=\varepsilon_{\rm cap}$, $\delta_*:=\delta_{\rm alt}/2$ and
$\eta_*:=\min\{1/2,1/(2B_{\omega}K_{\rm err})\}$. For an integer $b\ge1$, let
$n_0\ge2/\delta_{\rm alt}$ be at least the order threshold of
Theorem~\ref{thm:capacity:marked-numerical} for $b$.

By \eqref{eq:marked:initial-weights} and $\eta_*\le1/2$, every physical edge
has positive $\omega_0$-load, so it is a physical edge of a wheel in
$\mathcal W(\mathcal Q)$. As $\operatorname{phys}$ is injective on $E(R)$,
every arc $e$ of $R$ therefore belongs to a wheel in $\mathcal W(\mathcal Q)$.
Hence the auxiliary endpoints of $e$ are $(b,\pi)$-separated, which is the
distance hypothesis of Theorem~\ref{thm:capacity:marked-numerical}.

\paragraph{Step 1: Correcting the rim loads.}
Define
$z_R(e):=1-L_{\omega_0}(\operatorname{phys}(e))$ for $e\in E(R)$, so
$\|z_R\|_\infty\le\eta_*$. By injectivity, $L_{\omega_0}(\operatorname{phys}(e))$
is the total weight of the wheels whose rim contains the arc $e$.
Equation~\eqref{eq:marked:exact-degrees} gives $d_R^+=d_R^-$ and, by summing
its three identities, $|E(R^0)|=(c-1)|E(R^K)|$. Hence the all-ones vector
$\mathbf1\in\mathbb R^{E(R)}$ satisfies \eqref{eq:capacity:balance}. Every
wheel has one incoming and one outgoing rim arc at each of its rim vertices,
and has $c-1$ unmarked arcs and one marked arc, so its rim-load vector
satisfies the same equations, and so does $z_R$. The capacities $\mathbf1$ and
$\mathbf1+\kappa_{\rm w}z_R/\eta_*$ are nonnegative, as $\kappa_{\rm w}\le1$, satisfy
\eqref{eq:capacity:balance} and lie within $\kappa_{\rm w}\le\kappa_{\rm cap}$ of
$\mathbf1$. We apply Theorem~\ref{thm:capacity:marked-numerical}, using
\ref{item:mw:rim}, to $R^0$ and $R^K$, with each of these capacities playing the
role of $w$. Let $\lambda_0$ and $\lambda_1$ be the resulting cycle
weightings, respectively. The
family $\mathcal C$ of Theorem~\ref{thm:capacity:marked-numerical} is
$\mathcal C^K_{c,b}(R)$, since Definition~\ref{def:marked:common-paths} defines $\mathcal C^K_{c,b}(R)$ by the
same three conditions. Then $\psi:=(\eta_*/\kappa_{\rm w})(\lambda_1-\lambda_0)$ is a
signed weighting on $\mathcal C^K_{c,b}(R)$ with rim loads $z_R$ and
$|\psi(C)|\le K_1\eta_*n^{2-c}$.

\paragraph{Step 2: Lifting the cycle weights to marked wheels.}
Set $\Psi_R(W(C,u)):=\psi(C)/|U_C|$ for $u\in U_C$. Its rim loads equal
$z_R$, and the bound $|U_C|\ge\beta n$ in \ref{item:mw:extensions} gives
$|\Psi_R(W(C,u))|\le K_2\eta_*n^{1-c}$. A fixed spoke $vu$
belongs to at most $cn^{c-1}$ marked wheels: fix the position of $v$ relative
to the unique marked arc, then choose the other $c-1$ rim vertices. Thus
$|L_{\Psi_R}(vu)|\le K_3\eta_*$.

\paragraph{Step 3: Correcting the total spoke load at each hub.}
For $j\in\{0,K\}$, define $z^j$ on $V\times U$ by $z^j(vu):=1-L_{\omega_0+\Psi_R}(vu)$ if $vu\in E(H^j)$
and $z^j(vu):=0$ otherwise. Then $\|z^j\|_\infty\le K_4\eta_*$. Since the spoke types are disjoint, every wheel $W(C,u)$
containing a spoke $vu\in E(H^j)$ has $t_C(v)=j$. Hence at $v\in V$, a wheel has its
spoke at $v$ in $H^K$ exactly when its rim has a marked arc entering $v$, and
has one spoke at $v$ exactly when its rim has an arc leaving $v$. Since
$\omega_0+\Psi_R$ has unit rim loads, \eqref{eq:marked:exact-degrees} gives
\begin{equation*}
 \sum_{u\in U}z^K(vu)=d_{H^K}(v)-d_{R^K}^-(v)=0,\qquad
 \sum_{u\in U}(z^0(vu)+z^K(vu))=d_H(v)-d_R^+(v)=0,
\end{equation*}
so $\sum_{u\in U}z^j(vu)=0$ for every $v\in V$ and $j\in\{0,K\}$. At $u\in U$,
the last identity in \eqref{eq:marked:exact-degrees} and the ratio of $c-1$
unmarked spokes to one marked spoke in each wheel give
\begin{equation}
 \sum_vz^0(vu)=(c-1)\sum_vz^K(vu).
 \label{eq:marked:column-ratio}
\end{equation}
For distinct $u,u'\in U$ define
\begin{equation*}
 \Gamma_{u,u'}:=
 \frac1{|\mathcal C(u,u')|}\sum_{C\in\mathcal C(u,u')}
       \bigl(\ind_{W(C,u)}-\ind_{W(C,u')}\bigr).
\end{equation*}
For every $e\in\operatorname{phys}(E(R))$, $v\in V$ and $j\in\{0,K\}$, we have
$L_{\Gamma_{u,u'}}(e)=0$ and $\sum_{w\in N_{H^j}(v)}L_{\Gamma_{u,u'}}(vw)=0$, and
at every $w\in U$ the total spoke loads are
\begin{equation*}
 \sum_{v\in N_{H^K}(w)}L_{\Gamma_{u,u'}}(vw)
 =\mathbf1_{\{w=u\}}-\mathbf1_{\{w=u'\}},\qquad
 \sum_{v\in N_{H^0}(w)}L_{\Gamma_{u,u'}}(vw)
 =(c-1)(\mathbf1_{\{w=u\}}-\mathbf1_{\{w=u'\}}).
\end{equation*}
By \ref{item:mw:extensions}, every coefficient of $\Gamma_{u,u'}$ has
absolute value at most $\beta^{-1}n^{-c}$. Since at most $cn^{c-1}$ cycles
contain a fixed rim vertex, every spoke load of $\Gamma_{u,u'}$ has absolute
value at most $c/(\beta n)$.

Let $\zeta(u):=\sum_vz^K(vu)$ and $s:=|U|$. Then $\sum_u\zeta(u)=0$ and
$|\zeta(u)|\le K_4\eta_*n$. Define
$\Psi_{\rm col}:=\frac1s\sum_{u\ne u'}\zeta(u)\Gamma_{u,u'}$. For every $u\in U$,
\begin{equation*}
\begin{aligned}
 \sum_{v\in N_{H^K}(u)}L_{\Psi_{\rm col}}(vu)
 &=\frac{(s-1)\zeta(u)-\sum_{u'\ne u}\zeta(u')}{s}=\zeta(u),\\
 \sum_{v\in N_{H^0}(u)}L_{\Psi_{\rm col}}(vu)
 &=(c-1)\zeta(u)=\sum_{v\in V}z^0(vu).
\end{aligned}
\end{equation*}
The last equality uses \eqref{eq:marked:column-ratio}. Also
$L_{\Psi_{\rm col}}(e)=0$ for every rim edge $e$, and
$\sum_{u\in N_{H^j}(v)}L_{\Psi_{\rm col}}(vu)=0$ for $v\in V$ and
$j\in\{0,K\}$. A fixed wheel or spoke receives contributions only from the at
most $2(s-1)$ ordered pairs containing its hub, so the preceding bounds give
$|\Psi_{\rm col}(W(C,w))|\le K_5\eta_*n^{1-c}$ and
$|L_{\Psi_{\rm col}}(vu)|\le K_5\eta_*$.

\paragraph{Step 4: Correcting the remaining spoke errors.}
For each $j\in\{0,K\}$, define $r_j$ on $V\times U$ by
$r_j(vu):=z^j(vu)-L_{\Psi_{\rm col}}(vu)$ if $vu\in E(H^j)$ and $r_j(vu):=0$ otherwise.
For each $j$, Step~3 gives
\begin{equation*}
 \sum_{u\in U}r_j(vu)=0\ (v\in V),\qquad
 \sum_{v\in V}r_j(vu)=0\ (u\in U),\qquad
 \|r_j\|_\infty\le K_6\eta_*.
\end{equation*}
We apply Lemma~\ref{lem:four:sparse-alternating} with $H^j$, $V$, $U$,
$\varsigma_j$, $\max\{1,D_{\rm exc}\}$ and the restriction of $r_j$ to $E(H^j)$ playing the roles of $H$, $A$,
$B$, $p$, $D$ and $z$. Its hypotheses \textup{(i)}--\textup{(iii)} are the
intersection bounds in \ref{item:mw:spokes} with the same $\delta$ and with
the sets $E_x^j$ playing the role of $E_x$, and by
\eqref{eq:marked:spoke-budget},
$\delta+\max\{1,D_{\rm exc}\}/n+1/|U|\le\delta_*+1/n\le\delta_{\rm alt}$. It
gives coefficients $a_j(Q)$ on the ordered $4$-cycles of $H^j$ such that
\begin{equation}
 r_j=\sum_Q a_j(Q)\delta_Q,\qquad
 \sum_{Q:\,e\in E(Q)}|a_j(Q)|\le K_7\eta_*\quad(e\in E(H^j)).
 \label{eq:marked:alternating-load}
\end{equation}
For an ordered $4$-cycle $Q=(v,u,v',u')$ of $H^j$, all four spokes
$vu,v'u,v'u',vu'$ belong to $H^j$, so \ref{item:mw:extensions} gives
$|\mathcal F_j(v,v';u,u')|\ge\beta n^{c-1}$, and each tuple in this family
gives four wheels in $\mathcal W(\mathcal Q)$. Let $\Theta_{j,Q}$ be the
average, over these tuples, of
\begin{equation*}
 \ind_{W(C_j(v,\mathbf z),u)}-
 \ind_{W(C_j(v',\mathbf z),u)}+
 \ind_{W(C_j(v',\mathbf z),u')}-
 \ind_{W(C_j(v,\mathbf z),u')}.
\end{equation*}
Each rooted cycle occurs once with each sign, and each $z_i$ has the same
type in both rooted cycles, so the rim loads and the spokes at
$z_1,\ldots,z_{c-1}$ cancel. The spoke-load vector of $\Theta_{j,Q}$ is
$\delta_Q=\ind_{vu}-\ind_{v'u}+\ind_{v'u'}-\ind_{vu'}$ in type $j$.
Figure~\ref{fig:marked:four-wheel-correction} shows these cancellations.
\begin{figure}[htbp]
\centering
\begin{tikzpicture}[x=1cm,y=1cm,font=\small,>=stealth,
 dot/.style={circle,fill=black,inner sep=1.5pt},
 first/.style={blue!65!black,thick},
 second/.style={red!70!black,thick,dashed},
 shared/.style={green!35!black,very thick},
 spoke/.style={black!45,thin},
 tag/.style={fill=white,inner sep=1pt,font=\scriptsize}]

\coordinate (a) at (-2,0); \coordinate (b) at (2,0);
\coordinate (v) at (0,-1.4); \coordinate (vp) at (0,1.4);
\draw[shared,->] (a)--(b);
\draw[first,->] (v)--(a); \draw[first,->] (b)--(v);
\draw[second,->] (vp)--(a); \draw[second,->] (b)--(vp);
\foreach \n in {a,b,v,vp} {\node[dot] at (\n) {};}
\node[left] at (a) {$z_1$}; \node[right] at (b) {$z_{c-1}$};
\node[below] at (v) {$v$}; \node[above] at (vp) {$v'$};
\node[tag,above] at (0,0) {$z_1\to\cdots\to z_{c-1}$};
\node[align=center] at (0,-2.35) {Two rooted cycles\\with a common directed path};
\node at (7,2.2) {Signed wheel coefficients};
\node at (6,1.55) {$u$}; \node at (8.5,1.55) {$u'$};
\node[anchor=east] at (4.8,.8) {$C_j(v,\mathbf z)$};
\node[anchor=east] at (4.8,-.1) {$C_j(v',\mathbf z)$};
\draw (5.3,-.6) rectangle (9.2,1.25);
\draw (7.25,-.6)--(7.25,1.25); \draw (5.3,.35)--(9.2,.35);
\node at (6.25,.8) {$+1$}; \node at (8.25,.8) {$-1$};
\node at (6.25,-.1) {$-1$}; \node at (8.25,-.1) {$+1$};
\node[align=center] at (7.2,-1.45) {Zero load on every rim edge\\and on the spokes at $z_1,\ldots,z_{c-1}$};
\node at (3.3,-3.35)
 {Spoke-load vector: $\mathbf1_{vu}-\mathbf1_{v'u}+\mathbf1_{v'u'}-\mathbf1_{vu'}$};

\end{tikzpicture}
\caption{The four-wheel correction associated with
$\mathbf z\in\mathcal F_j(v,v';u,u')$ for an ordered $4$-cycle
$Q=(v,u,v',u')$ of $H^j$.
Opposite signs cancel the loads on rim edges and on the spokes at
$z_1,\ldots,z_{c-1}$, leaving only the displayed root-spoke loads.
Types are omitted from the left panel.}
\label{fig:marked:four-wheel-correction}
\end{figure}
For fixed $Q$ and $W(C,w)$, at most $4c$ choices of a tuple
$\mathbf z\in\mathcal F_j(v,v';u,u')$ and one of the four terms
in the signed sum contribute to $\Theta_{j,Q}(W(C,w))$, so the lower bound on
$|\mathcal F_j(v,v';u,u')|$ gives $|\Theta_{j,Q}(W(C,w))|\le K_8n^{1-c}$.
Whenever $\Theta_{j,Q}(W(C,w))\ne0$, some $z\in V(C)$
satisfies $zw\in E(Q)$ and $t_C(z)=j$.
Equation~\eqref{eq:marked:alternating-load} therefore gives
\begin{equation*}
 \begin{aligned}
 \left|\sum_{j,Q}a_j(Q)\Theta_{j,Q}(W(C,w))\right|
 &\le K_8n^{1-c}\sum_{z\in V(C)}
       \sum_{\substack{Q\in\vec{\mathcal C}_4(H^{t_C(z)})\\zw\in E(Q)}}
       |a_{t_C(z)}(Q)|\\
 &\le cK_7K_8\eta_*n^{1-c}.
 \end{aligned}
\end{equation*}
Write $\Psi_{\rm alt}:=\sum_{j,Q}a_j(Q)\Theta_{j,Q}$. It has zero rim loads,
and since the spoke types are disjoint, its spoke loads on $H^j$ are $r_j$.

\paragraph{Step 5: Positivity of the coefficients.}
Set $\omega:=\omega_0+\Psi_R+\Psi_{\rm col}+\Psi_{\rm alt}$.
The load equalities in Steps 2--4 give $L_\omega(e)=1$ for all
$e\in E_{\rm phys}(\mathcal Q)$. Their coefficient bounds give
\begin{equation*}
 |\omega(W(C,u))-\omega_0(W(C,u))|\le K_{\rm err}\eta_*n^{1-c}
 \le\frac{n^{1-c}}{2B_{\omega}}.
\end{equation*}
Since $B_{\omega}+1/(2B_{\omega})\le2B_{\omega}$, these bounds and
\eqref{eq:marked:initial-weights} prove \eqref{eq:marked:exact-weights}.
\end{proof}

Lemma~\ref{lem:completion:marked-wheel-changes} below bounds how the potential loads
$\widehat L_e$ of the next definition and the common-cycle and common-path counts
change when edges change.

\begin{definition}[Potential marked wheel loads]\label{gls:potential-marked-wheel-loads}
\label{def:marked:potential-loads}
Let $c\ge8$ and $b\ge0$ be integers, let $V,U$ be disjoint finite sets,
let $P$ be a simple graph on $V$, and let $\pi$ be a permutation of $V$. In the following
formulas typed arcs and spokes are
triples, not their unordered physical images. The physical image map
\eqref{eq:physical:image-map} is defined on all triples $(x,y,j)$ with
$x,y\in V$ and $j\in\{0,K\}$.
The potential arcs and spokes are
\begin{equation*}
 \mathfrak E_P:=
 \{(x,y,j):x,y\in V,\ x\ne y,\ j\in\{0,K\},\ \operatorname{phys}(x,y,j)\in E(P)\}
 \mathbin{\dot\cup} (V\times U\times\{0,K\}).
\end{equation*}
Let $\mathcal Q=(R^0,R^K,H^0,H^K)$ with $E(\mathcal Q)\subseteq\mathfrak E_P$.
Fix a family $\mathcal W_0$ of marked $c$-wheels whose typed arcs and
spokes belong to $\mathfrak E_P$, with distinct, loopless physical
edges in each wheel. For counts restricted to $(b,\pi)$-separated rims,
choose $\mathcal W_0$ to contain only wheels with $(b,\pi)$-separated
rim vertices.
Let $w_0:\mathcal W_0\to\mathbb R_{\ge0}$.

For $e\in\mathfrak E_P$, we define the \emph{potential marked wheel load} of $e$ by
\begin{equation}
 \widehat L_e(\mathcal Q;w_0):=
 \sum_{\substack{W(C,u)\in\mathcal W_0\\e\in E(W(C,u))}}w_0(W(C,u))
       \prod_{f\in E(W(C,u))\setminus\{e\}}\ind_{\{f\in E(\mathcal Q)\}}.
 \label{eq:loads:marked-potential-seed}
\end{equation}
When $w_0$ is fixed, we write $\widehat L_e(\mathcal Q):=\widehat L_e(\mathcal Q;w_0)$.
The set $\mathfrak E_P$, the wheel family $\mathcal W_0$
and the function $w_0$ remain fixed as $\mathcal Q$ varies.
We write $\widehat L_e$ when $\mathcal Q$ is fixed.
\end{definition}
In Definition~\ref{def:marked:potential-loads}, the product in \eqref{eq:loads:marked-potential-seed} omits precisely the indicator $\ind_{\{e\in E(\mathcal Q)\}}$
of the root $e$.
The formula is defined even when $e\notin E(\mathcal Q)$, and does
not require the physical image map to be injective on all of $E(\mathcal Q)$.
For $P$, $\pi$ and $d$ as in Section~\ref{sec:four:completion-samples}, the set
$\mathfrak E^{\rm mark}$ of Definition~\ref{def:completion:marked-host} consists of the
typed spokes of $\mathfrak E_P$ and of its typed arcs with $(3d,\pi)$-separated
auxiliary endpoints.
\Needspace{14\baselineskip}
\begin{lemma}
\label{lem:completion:marked-wheel-changes}
Let $c\ge8$ be an integer and let $B_{\omega}>0$. There is
$C_{\rm stab}=C_{\rm stab}(c,B_{\omega})$ such that the following holds for every integer $b\ge0$.
Let $P$ be a graph on $V$, let $\pi$ be a permutation of $V$,
and let $U$ be disjoint from $V$, with $n=|V|>0$ and $|U|\le2n$.
Let $\mathfrak E_P$ be as in Definition~\ref{def:marked:potential-loads}, and let
$\mathcal W_0$ be any family of marked $c$-wheels as in that definition.
Let $\mathcal Q=(R^0,R^K,H^0,H^K)$ and
$\widetilde{\mathcal Q}=(\widetilde R^0,\widetilde R^K,
\widetilde H^0,\widetilde H^K)$ have edge sets in $\mathfrak E_P$, with
$E(H^0)\cap E(H^K)=E(\widetilde H^0)\cap E(\widetilde H^K)=\varnothing$.
Let $w_0:\mathcal W_0\to[0,B_{\omega}n^{1-c}]$.
In both graphs we use the families of Definition~\ref{def:marked:common-paths}
with the same $c,b,\pi$. A cycle in $\mathcal C(u,u')$ requires all its rim arcs
and its prescribed spokes at both hubs. A tuple in $\mathcal F_j(v,v';u,u')$
requires the rim arcs of both rooted cycles and the prescribed spokes from
each tuple entry to both hubs. No type-$j$ spoke from $v$ or $v'$ to a hub in
$\{u,u'\}$ is required.
Suppose $t\ge0$ and
$\Delta_*(\mathcal Q\triangle\widetilde{\mathcal Q})\le t$.
Then
\begin{equation*}
\begin{aligned}
 |\widehat L_e(\widetilde{\mathcal Q};w_0)-\widehat L_e(\mathcal Q;w_0)|
 &\le C_{\rm stab}t/n &&(e\in\mathfrak E_P),\\
 \bigl||\mathcal C(u,u';\widetilde{\mathcal Q})|
             -|\mathcal C(u,u';\mathcal Q)|\bigr|
 &\le C_{\rm stab}t n^{c-1} &&(u,u'\in U),\\
 \bigl||\mathcal F_j(v,v';u,u';\widetilde{\mathcal Q})|
             -|\mathcal F_j(v,v';u,u';\mathcal Q)|\bigr|
 &\le C_{\rm stab}t n^{c-2}
 &&\substack{v\ne v'\in V,\ u,u'\in U,\\j\in\{0,K\}}.
\end{aligned}
\end{equation*}
\end{lemma}
\begin{proof}
We apply Lemma~\ref{lem:pr:weighted-count-change} to each of the three sums,
with $n$ and $t$ playing the roles of $a$ and $u_{\rm ch}$, and with
$f,q,J,B_Z$ as in the following table.
\begin{equation*}
\begin{array}{c|c|c|c|c}
 \text{function}&f&q&J&B_Z\\\hline
 \widehat L_e&c-1&2c-1&2c!&B_{\omega}\\
 n^{-c}|\mathcal C(u,u';\mathcal Q)|&c&3c&2c!&1\\
  n^{1-c}|\mathcal F_j(v,v';u,u';\mathcal Q)|&c-1&3c&1&1
\end{array}
\end{equation*}
Its set $D$ lies in $\mathcal Q\triangle\widetilde{\mathcal Q}$, so
$\Delta_*(D)\le t$. The first sum uses the same $\mathcal W_0$ and $w_0$ for
$\mathcal Q$ and $\widetilde{\mathcal Q}$, the index sets of the last two
sums, namely all cycles or tuples satisfying the type, separation and
physical-edge conditions in Definition~\ref{def:marked:common-paths}, are the
same for both, and the coefficients are at most $B_Zn^{-f}$. The roots are
the auxiliary endpoints of $e$, the hubs in $\{u,u'\}$, and $v,v'$ together
with the hubs in $\{u,u'\}$, respectively, and the free vertices are the other $c-1$ vertices of the wheel,
the $c$ rim vertices of the cycle, and $z_1,\ldots,z_{c-1}$, respectively.
If no wheel of $\mathcal W_0$ contains $e$, then $\widehat L_e$ vanishes for
both graphs. Otherwise, for a rim arc $e=(x,y,j)$ from $x$ to $y$, we list the
hub of the wheel first and then the other $c-2$ rim vertices along the rim,
starting at the head of the rim arc leaving $y$. For a spoke $e=(x,h,j)$ with
$x\in V$ and $h\in U$, we list the $c-1$ rim vertices other than $x$ along the
rim, starting at the head of the rim arc leaving $x$. In both cases the tuple
fixes the wheel up to the choice of its type-$K$ arc, so at most $c\le2c!$
terms share it. We list the rim vertices of each cycle indexing the second sum
along the cycle, starting at the head of its type-$K$ arc, and each tuple
indexing the third sum as $(z_1,\ldots,z_{c-1})$, so at most one term of each
of these two sums has a given tuple. The
required edges are the other $2c-1$ arcs and spokes of the wheel, the rim
arcs of the cycle and its spokes at both hubs, and the rim arcs of both rooted
cycles and the spokes from $z_1,\ldots,z_{c-1}$ to both hubs, respectively,
at most $3c$ edges in each of the last two cases. If $u=u'$, the spokes
from a vertex to the two hubs coincide, so each cycle or tuple
is still counted once, with fewer required edges. The root spokes
$vu,v'u,vu',v'u'$ are not required. Every required edge has a free
endpoint, and at most $q$ pairs of roots and free vertices can carry one.
Each free vertex ranges over $V$ or over $U$, so $|A_j|\le2n$ and
$|\bigcup_jA_j|\le3n$, as $|U|\le2n$. Since $K_{\rm prod}$ is increasing in
each argument, we may take
$C_{\rm stab}:=K_{\rm prod}(c,3c,2c!,\max\{1,B_{\omega}\})$. A type change
contributes both the removed and the inserted edge to the symmetric
difference, and no physical injectivity is used.
\end{proof}

\section{Divisibility correction without changing types}\label{sec:four:divisibility-correction}
Theorem~\ref{thm:weights:marked-numerical} requires the marked degree
identities~\eqref{eq:marked:exact-degrees} exactly, but in our applications
they hold only up to a small error. Lemma~\ref{lem:four:typed-correction}
makes them exact by deleting a subgraph $J$ of small maximum auxiliary
incidence degree $\Delta_{\rm aux}(J)$. The remaining edges keep their
types, and the remaining rim arcs keep their directions. The lemma
is used in
Lemma~\ref{lem:new:relative-marked-packing} and in the proof of
Lemma~\ref{lem:completion:marked-cover-down}. In both applications,
\eqref{eq:physical:degree-comparison} bounds the maximum physical incidence degree
of $J$ by $2\Delta_{\rm aux}(J)$. The corresponding lemma for ordinary wheels
is Lemma~\ref{lem:new:relative-ordinary-correction}.

\paragraph{The four balance differences.}
Let $c\ge4$ be an integer and let $V,U$ be disjoint finite sets.
For digraphs $R^0,R^K$ on $V$ and
bipartite graphs $H^0,H^K$ on $(V,U)$, we write
$\mathcal Q:=(R^0,R^K,H^0,H^K)$. Unions of different types below are
disjoint unions, in which every arc and spoke keeps its type. Recall from
Definition~\ref{def:marked-wheel-divisibility} the four balance differences of $\mathcal Q$,
\begin{equation}
\begin{split}
 a^+(v)&=d^+_{R^0}(v)+d^+_{R^K}(v)-d_{H^0}(v)-d_{H^K}(v),\\
 a^-(v)&=d^-_{R^0}(v)+d^-_{R^K}(v)-d_{H^0}(v)-d_{H^K}(v),\\
 a^K(v)&=d^-_{R^K}(v)-d_{H^K}(v)\qquad(v\in V),\\
 a^{\rm hub}(w)&=d_{H^0}(w)-(c-1)d_{H^K}(w)\qquad(w\in U),
\end{split}
\label{eq:typed:imbalance}
\end{equation}
and that $\mathcal Q$ is marked $c$-wheel-divisible if all four vanish.
For a digraph $R$, $D_R$ and
$\beta_R$ are the bipartite representation and the bijection
in~\eqref{eq:digraph:bipartite-representation}.

\Needspace{7\baselineskip}
\begin{lemma}
\label{lem:four:typed-correction}
Let $c\ge4$ be an integer, let $\omega,h>0$, and let $0<\delta_0<1/4$.
Let $0<1/n\ll\eta\ll\xi\ll1/c,\omega,h,\delta_0$.
Let $V,U$ be disjoint with $|V|=n$ and
$\omega n\le|U|\le n$. Let $R^0,R^K$ be digraphs on $V$ and
$H^0,H^K$ bipartite graphs on $V,U$, and let
$\mathcal Q:=(R^0,R^K,H^0,H^K)$. Let $a^+,a^-,a^K,a^{\rm hub}$ be the
four functions in \eqref{eq:typed:imbalance} for this tuple. For each $j\in\{0,K\}$, let $F_{R,j}\subseteq D_{R^j}$ and $F_{H,j}\subseteq H^j$ be subgraphs, and suppose that both $D_{R^j}-F_{R,j}$ and $H^j-F_{H,j}$ satisfy the $(\delta_0,h)$ large-cut condition~\eqref{eq:cuts:large}. Suppose also that
\begin{equation*}
 |a^+(v)|,|a^-(v)|,|a^K(v)|\le\eta n\quad(v\in V),\qquad
 |a^{\rm hub}(w)|\le\eta n\quad(w\in U).
\end{equation*}
Then there are subgraphs $J_R^j\subseteq R^j$ and $J_H^j\subseteq H^j$ with
\begin{equation*}
 \beta_{R^j}(E(J_R^j))\cap E(F_{R,j})=\varnothing,\qquad
 E(J_H^j)\cap E(F_{H,j})=\varnothing\quad(j\in\{0,K\}),
\end{equation*}
such that $(R^0-J_R^0,R^K-J_R^K,H^0-J_H^0,H^K-J_H^K)$ is marked
$c$-wheel-divisible. Let
\begin{equation*}
 J:=E(J_R^0)\mathbin{\dot\cup} E(J_R^K)
   \mathbin{\dot\cup} E(J_H^0)\mathbin{\dot\cup} E(J_H^K),
\end{equation*}
where the disjoint union retains the types. Then $\Delta_{\rm aux}(J)\le100c\xi n$.
\end{lemma}
\begin{proof}
We apply Lemma~\ref{lem:prelim:normalized-demands} to
$H^j-F_{H,j}$ and $D_{R^j}-F_{R,j}$ for $j\in\{0,K\}$, with
$\delta_0$ playing the role of $\delta$. Every mean below is at least $\omega\xi n/3$, and every
prescribed degree differs from its mean by at most
$3+4\eta n\le\delta_0\omega\xi n/3$. So every demand has relative error at
most $\delta_0$.

\paragraph{Step 1: Choosing the bipartite deletions.}
Set $s:=|U|$, $k:=\lfloor\xi n\rfloor$, $T:=sk$ and $\mu:=T/n$, and choose
integers $a_v$ of sum $T$ with $a_v=\mu\pm 1$. For $J_H^K$ we prescribe
degree $k$ at each $w\in U$ and $a_v$ at each $v\in V$. For $J_H^0$ we
prescribe $h_w:=(c-1)k+a^{\rm hub}(w)$ at each $w\in U$, set
$T_H:=\sum_{w\in U}h_w$, and choose integers $h_v$ of sum $T_H$ with
$h_v=T_H/n\pm 1$. Write $B_U:=\sum_{w\in U}a^{\rm hub}(w)$ and $B_j:=\sum_{v\in V}a^j(v)$ for
$j\in\{+,-,K\}$. Then $T_H=(c-1)T+B_U$, $|B_U|\le s\eta n$ and
$|B_j|\le\eta n^2$. Since $k\ge\xi n/2$, we have $\mu\ge\omega\xi n/2$.
The demands for $J_H^K$ have means $k$ on $U$ and $\mu$ on $V$, with
deviations at most $1$. Those for $J_H^0$ have means $T_H/s$ on $U$ and
$T_H/n$ on $V$, with deviations $|a^{\rm hub}(w)-B_U/s|\le2\eta n$ and at most $1$.
Also $T\le\xi ns$ and $T_H\le c\xi ns\le hns/2$. So
Lemma~\ref{lem:prelim:normalized-demands} with parts $(V,U)$, first for
$H^K-F_{H,K}$ with total $T$ and then for $H^0-F_{H,0}$ with total $T_H$,
gives $J_H^K$ and $J_H^0$ with these degrees.

\paragraph{Step 2: Choosing the rim deletions.}
Set $T_K:=T+B_K$. For $J_R^K$ prescribe indegree $a_v+a^K(v)$,
and choose outdegrees $k_v$ of sum $T_K$ with
$k_v=T_K/n\pm 1$.
For $J_R^0$ prescribe
\begin{equation}
 g_v^+:=h_v+a_v+a^+(v)-k_v,\qquad
 g_v^-:=h_v+a^-(v)-a^K(v).
 \label{eq:typed:ordinary-demands}
\end{equation}
We have $B_+=B_-$, because each digraph has equal total indegree and
outdegree, so both totals in \eqref{eq:typed:ordinary-demands} equal
$T_0:=T_H+B_--B_K$. The marked demands deviate from their mean
$T_K/n\ge\omega\xi n/3$ by at most $1+2\eta n$. For the unmarked demands,
the mean is $T_0/n\ge(c-1)\mu-3\eta n\ge\omega\xi n/3$, and
\begin{equation*}
\begin{aligned}
 g_v^+-T_0/n
 &= (h_v-T_H/n)+(a_v-T/n)+(a^+(v)-B_+/n)
       -(k_v-T_K/n),\\
 g_v^--T_0/n
 &= (h_v-T_H/n)+(a^-(v)-B_-/n)-(a^K(v)-B_K/n).
\end{aligned}
\end{equation*}
So $g_v^+$ and $g_v^-$ deviate from $T_0/n$ by at most $3+2\eta n$ and
$1+4\eta n$, respectively. Also $T_K\le2\xi n^2$ and
$T_0\le2c\xi n^2\le hn^2/2$. We apply
Lemma~\ref{lem:prelim:normalized-demands} with parts
$(V_{\rm out},V_{\rm in})$ to $D_{R^K}-F_{R,K}$ with total $T_K$ and
demands $k_v$ on $v_{\rm out}$ and $a_v+a^K(v)$ on $v_{\rm in}$, and to
$D_{R^0}-F_{R,0}$ with total $T_0$ and demands $g_v^+$ on $v_{\rm out}$ and
$g_v^-$ on $v_{\rm in}$. If
$D_K',D_0'$ are the resulting bipartite subgraphs, then the arc sets
$E(J_R^j):=\beta_{R^j}^{-1}(E(D_j'))$, $j\in\{0,K\}$, have the prescribed
degrees and avoid the excluded edges.

\paragraph{Step 3: The remaining degree identities and deletion bounds.}
At $v\in V$ the removed total outdegree, indegree and bipartite
degree are, respectively, $h_v+a_v+a^+(v)$, $h_v+a_v+a^-(v)$ and
$h_v+a_v$. The removed marked indegree is $a_v+a^K(v)$ and the removed
marked bipartite degree is $a_v$. At $w\in U$,
$h_w-(c-1)k=a^{\rm hub}(w)$. Subtracting these degrees in
\eqref{eq:typed:imbalance} shows that all four functions vanish for
$(R^0-J_R^0,R^K-J_R^K,H^0-J_H^0,H^K-J_H^K)$.

By the bounds on $T,T_H,T_K,T_0$, every mean above is at most $2c\xi n$,
so every prescribed degree is at most $2c\xi n+3+4\eta n\le3c\xi n$. A vertex $v\in V$ has six kinds
of incidence in $J$ and a hub $w\in U$ has two, so
$d_{\rm aux}(v;J)\le18c\xi n$ and $d_{\rm aux}(w;J)\le6c\xi n$. Hence
$\Delta_{\rm aux}(J)\le18c\xi n$, which gives the stated bound.
\end{proof}

\section{Approximate wheel packings after sparse corrections}\label{sec:four:approximate-packings}

We obtain approximate wheel packings from extended graphs whose degree
identities hold up to a small error. They are used in the cover-down steps,
Lemmas~\ref{lem:completion:ordinary-cover-down}
and~\ref{lem:completion:marked-cover-down}. A deletion of small maximum
degree makes the identities exact
(Lemma~\ref{lem:new:relative-ordinary-correction}, and
Lemma~\ref{lem:four:typed-correction} in the marked case).
Theorems~\ref{thm:pr:ordinary-wheel-weights}
and~\ref{thm:weights:marked-numerical} then give fractional wheel
decompositions with exact loads. As in the approximate decomposition of
Keevash and Staden~\cite[proof of Lemma~7.1]{KeevashStaden2022}, we select
edge-disjoint wheels by finding a hypergraph matching. We obtain this matching
from Lemma~\ref{lem:new:weighted-resource-matching}, a consequence of the
theorem of Ehard, Glock and Joos~\cite[Theorem~1.2]{EGJ2020}. As the
loads are exact, the remainder bound $\gamma n$ can be chosen after the
permitted error in the loads of the given weights.

\begin{lemma}
\label{lem:new:relative-ordinary-correction}
Let $r\ge3$ be an integer, let $\omega,h>0$, and let $0<\delta_0<1/4$.
Let $0<1/n\ll\eta\ll\xi\ll1/r,\omega,h,\delta_0$.
Let $R$ be a simple graph on $V$, with $|V|=n$, and
let $H$ be a simple bipartite graph on $V,U$, with
$\omega n\le s:=|U|\le n$.
Let $F_R\subseteq R$ and $F_H\subseteq H$ be forbidden subgraphs,
let $\vec R$ be an orientation of $R-F_R$,
and let $D_{\vec R}$ be its bipartite representation.
Suppose $D_{\vec R}$ and $H-F_H$ satisfy the $(\delta_0,h)$ large-cut condition
\eqref{eq:cuts:large} with part sizes $(n,n)$ and $(n,s)$, respectively.
Let $b(v):=d_R(v)-2d_H(v)$ for $v\in V$, and assume
$|b(v)|\le\eta n$ for every $v\in V$.
Then there are subgraphs $J_R\subseteq R-F_R$ and $J_H\subseteq H-F_H$
such that
\begin{equation*}
 d_{R-J_R}(v)=2d_{H-J_H}(v)\quad(v\in V),\qquad
 \Delta(J_R\cup J_H)\le10\xi n.
 \tag{Deg}\label{eq:new:late:O5}
\end{equation*}
Moreover $r\mid d_{H-J_H}(u)$ for every $u\in U$.
\end{lemma}
\begin{proof}
For each $u\in U$, let $k_u$ be the integer in
$[\lfloor\xi n\rfloor,\lfloor\xi n\rfloor+r-1]$ congruent
to $d_H(u)$ modulo $r$, and set $T:=\sum_u k_u$.
In $J_H$ we prescribe degree $k_u$ at $u\in U$ and integer degrees
$h_v=T/n\pm1$ of total $T$ at the vertices $v\in V$.
Since $k_u=T/s\pm(r-1)$, $T/s\ge\lfloor\xi n\rfloor$ and
$T/n\ge\omega\lfloor\xi n\rfloor$, the hierarchy gives $k_u\in(1\pm\delta_0)T/s$
and $h_v\in(1\pm\delta_0)T/n$. Also
$T\le s(\xi n+r)\le2\xi ns\le hns/2$. With the assumed cut condition,
Lemma~\ref{lem:prelim:normalized-demands}, with $H-F_H$, $V$, $U$, $n$, $s$,
$T$ and $\delta_0$ playing the roles of $B$, $X$, $Y$, $a$, $b$, $M$ and
$\delta$, gives, for these integer demands, a subgraph $J_H\subseteq H-F_H$
with these degrees.

Next we prescribe degree $g_v:=2h_v+b(v)$ at $v$ in $J_R$. These integers
are positive by the hierarchy, and $\sum_vg_v=2T+2|E(R)|-2|E(H)|$ is even.
So there are integers $g_v^+,g_v^-$ with $g_v^++g_v^-=g_v$,
$|g_v^+-g_v^-|\le1$ and $\sum_vg_v^+=\sum_vg_v^-=:M$. With
$\bar b:=n^{-1}\sum_v b(v)$,
\begin{equation*}
 \frac Mn=\frac Tn+\frac{\bar b}{2},\qquad
 \left|g_v^\pm-\frac Mn\right|
 \le |h_v-T/n|+\frac{|b(v)-\bar b|}{2}+\frac12
 \le\frac32+\eta n.
\end{equation*}
By the hierarchy, $M/n\ge\omega\lfloor\xi n\rfloor-\eta n/2\ge\omega\xi n/4$,
$3/2+\eta n\le\delta_0\omega\xi n/4\le\delta_0M/n$ and
$M\le2\xi ns+\eta n^2/2\le3\xi n^2\le hn^2/2$.
Lemma~\ref{lem:prelim:normalized-demands}, with $D_{\vec R}$, $V_{\rm out}$,
$V_{\rm in}$, $n$, $n$ and $\delta_0$ playing the roles of $B$, $X$, $Y$, $a$,
$b$ and $\delta$, gives, for the total $M$ and the demands $g_v^+$ on
$v_{\rm out}$ and $g_v^-$ on $v_{\rm in}$, an edge set of $D_{\vec R}$. Its preimage under $\beta_{\vec R}$ is a set of arcs of
$\vec R$, which avoids $F_R$. As $\vec R$ has one arc for each edge of
$R-F_R$, the underlying graph $J_R$ of these arcs is simple and has degree
$g_v$ at each $v\in V$.

Now $d_{R-J_R}(v)-2d_{H-J_H}(v)=b(v)-g_v+2h_v=0$. As
$h_v\le T/n+1\le\xi n+r+1$, we have $g_v\le2\xi n+2r+2+\eta n\le4\xi n$,
and every degree prescribed in $J_H$ is at most $2\xi n$, by the hierarchy.
This gives \eqref{eq:new:late:O5}. Finally, $d_{H-J_H}(u)=d_H(u)-k_u$ is
divisible by $r$ by the choice of $k_u$.
\end{proof}

\subsection{Approximate ordinary wheel packings}

\begin{lemma}
\label{lem:four:wheel-rounding}
Let $r\ge3$ be an integer, and let $C,C_V,\gamma>0$.
There is $n_0=n_0(r,C,C_V,\gamma)$ such that the following holds for every $n\ge n_0$.
Let $\mathcal G=(V,U,R,H)$ be an extended graph with $|V|+|U|\le C_Vn$,
and let $\omega$ be a fractional $r$-wheel decomposition of $\mathcal G$
satisfying $\omega(W)\le Cn^{1-r}$ for every $W\in\mathcal W_r(\mathcal G)$.
Then there is an $r$-wheel packing
$\mathcal P\subseteq\{W\in\mathcal W_r(\mathcal G):\omega(W)>0\}$ such that
\begin{equation*}
 L:=\mathcal G-\bigcup_{W\in\mathcal P}W
 \qquad\text{satisfies}\qquad \Delta(L)\le\gamma n.
\end{equation*}
\end{lemma}
\begin{proof}
Set $K_0:=(r+1)!\,C_V^{r-2}$, and let $n_0$ be sufficiently large in terms of
$r,C,C_V,\gamma$.
Let $\mathcal H$ be the $2r$-uniform hypergraph with
\begin{equation*}
 V(\mathcal H):=E(R)\mathbin{\dot\cup} E(H),\qquad
 E(\mathcal H):=\{W\in\mathcal W_r(\mathcal G):\omega(W)>0\},\qquad
 \iota_{\mathcal H}(W):=E(W),
\end{equation*}
and give the edge $W$ weight $\omega(W)$. This is a perfect fractional
matching of $\mathcal H$. Two distinct edges of $\mathcal G$ have at least
three vertices in total. A wheel containing both is determined by an ordering
of its $r+1$ vertices, at most $r-2$ of which are not vertices of the two
edges. As $|V\cup U|\le C_Vn$, the two edges therefore lie together in at most
$(r+1)!\,(C_Vn)^{r-2}=K_0n^{r-2}$ wheels, and their weighted codegree is at
most $K_0C/n$. For $v\in V\cup U$, let
$S_v:=\{e\in E(R)\cup E(H):v\in e\}$. We apply
the weighted hypergraph matching lemma (Lemma~\ref{lem:new:weighted-resource-matching}) with $2r$, $3$, $K_0C$,
$\gamma/2$ and $\gamma/(2C_V)$ playing the roles of $r$, $B$, $C_{\rm cg}$, $a$ and
$\gamma$, with no functions $g$, and with the sets $S_v$ of size at least
$\gamma n/2$. This is possible, since $n$ is sufficiently large and there are
at most $C_Vn\le n^3$ such sets, each of size at most $C_Vn$, and at most
$C_V^2n^2\le n^3$ vertices of $\mathcal H$. The resulting matching is an
edge-disjoint $r$-wheel packing $\mathcal P$. It leaves at most
$(\gamma/(2C_V))C_Vn=\gamma n/2$ elements of each such $S_v$ uncovered, and
every other $S_v$ has fewer than $\gamma n/2$ elements. As $d_L(v)$ is the
number of uncovered elements of $S_v$, this gives $\Delta(L)\le\gamma n$.
\end{proof}

\begin{lemma}
\label{lem:new:relative-ordinary-packing}
Let $r\ge3$ be an integer, let $\alpha,\omega,\beta,h_{\rm cut}>0$,
$B_{\omega}>1$ and $0<\delta_{\rm cut}<1/4$, and let $k\ge\max\{r+2,m_0(r,\alpha/4)\}$ be an integer, where $m_0$ is from Lemma~\ref{lem:four:edge-isolator}.
There is $\varepsilon_*>0$ such that for every $\gamma>0$ there are
$\eta>0$ and $n_0\in\mathbb N$ with the following property.

Let $n\ge n_0$, let $V,U$ be disjoint with $|V|=n$ and
$\omega n\le|U|\le n$, let $P,F$ be graphs on $V$, let
$R\subseteq P-E(F)$, and let $H\subseteq V\times U$.
Let $\vec R$ be an orientation of $R$ and let $D_{\vec R}$ be its bipartite representation.
For $xy\in E(R)$ and $u\in N_H(x)\cap N_H(y)$, let $\mathcal S(xy,u)$
consist of the $k$-sets $S$ with $\{x,y\}\subseteq S\subseteq N_H(u)$ such that $S$ is independent in $F$, $R[S]=P[S]$, and
$\delta(P[S])\ge(\delta_{C_r}+\alpha/4)k$, as in \eqref{eq:ordinary:isolator-sets} with $\delta_{C_r}$ playing the role of $\vartheta$.
Let $\mathcal T(v,u,u')$ be the family of labeled configurations defined in
Section~\ref{sec:ordinary:transfer-configurations}, whose edges in $R$ lie in
$R[N_H(u)\cap N_H(u')]$. Each specifies an $r$-cycle $C$ with a starting vertex and
direction of traversal and, for each $x\in V(C)$, an ordered path on $r-1$
vertices that forms an $r$-cycle with $x$ and another with $v$.
The cycle $C$ and the paths are pairwise vertex-disjoint and avoid $v$.
Their vertices together with $v$ form
an independent set in $F$.
Assume
\begin{equation*}
\begin{gathered}
 d_R(v)=2d_H(v)\pm \eta n\quad(v\in V),\\
 \sum_{u\in N_H(x)\cap N_H(y)}|\mathcal S(xy,u)|\ge\beta n^{k-1}
       \quad(xy\in E(R)),\\
 |\mathcal T(v,u,u')|\ge\beta n^{r^2}
       \quad(v\in V,\ u\ne u'\in N_H(v)).
\end{gathered}
\end{equation*}
Let
\begin{equation*}
 \mathcal W:=\{(C,u)\in\mathcal W_r((V,U,R,H)):
                 V(C)\text{ is independent in }F\}.
\end{equation*}
Suppose $w_0:\mathcal W\to\mathbb R_{\ge0}$ satisfies
\begin{equation*}
 B_{\omega}^{-1}n^{1-r}\le w_0(W)\le B_{\omega}n^{1-r}\quad(W\in\mathcal W),\qquad
 \sum_{W\ni e}w_0(W)=1\pm \varepsilon_*
       \quad(e\in E(R)\cup E(H)).
\end{equation*}
Assume $H$ and $D_{\vec R}$ satisfy the $(\delta_{\rm cut},h_{\rm cut})$ large-cut condition
\eqref{eq:cuts:large}. Then there is a packing
$\mathcal P\subseteq\mathcal W$ whose remainder
$L:=(R\cup H)-\bigcup_{W\in\mathcal P}E(W)$ satisfies
\begin{equation}
 \Delta(L)\le\gamma n.
 \label{eq:packing:ordinary-output}
\end{equation}
\end{lemma}
\begin{proof}
Let $\varepsilon_W$ be the constant $\eta_0$ of
Theorem~\ref{thm:pr:ordinary-wheel-weights} with $\delta_{C_r}$ and $\beta/2$ playing the roles of
$\vartheta$ and $\gamma$, and let $C_{\rm stab}=C_{\rm stab}(r,k,B_{\omega})$ be the constant of
Lemma~\ref{lem:completion:ordinary-wheel-changes}.
We choose
\begin{equation*}
 0<\varepsilon_*\ll\varepsilon_W,\alpha,\omega,\beta,h_{\rm cut},\delta_{\rm cut},
 1/B_{\omega},1/C_{\rm stab},1/k,1/r.
\end{equation*}
For each $\gamma>0$, we choose $\eta,\xi>0$ with
\begin{equation*}
 0<1/n\ll\eta\ll\xi\ll\gamma,\varepsilon_*.
\end{equation*}

\paragraph{Step 1: Exact degree identities.}
Lemma~\ref{lem:new:relative-ordinary-correction}, applied to $R,H$ with
$h_{\rm cut}$ and $\delta_{\rm cut}$ playing the roles of $h$ and $\delta_0$ and with empty
forbidden subgraphs, gives
$J_R\subseteq R$ and $J_H\subseteq H$ with \eqref{eq:new:late:O5}. Let
$R^-:=R-J_R$ and $H^-:=H-J_H$. Then $d_{R^-}(v)=2d_{H^-}(v)$ for every
$v\in V$, and $\Delta(J_R\cup J_H)\le10\xi n$.

\paragraph{Step 2: Weight correction and approximate packing.}
As $w_0$ weights the wheels of $\mathcal W_r(P;F)$ contained in $(R,H)$, the
paragraph after Lemma~\ref{lem:completion:ordinary-wheel-changes} applies to these $J_R,J_H$, with $\delta_{C_r}$ and $10\xi$ playing the roles of $\vartheta$ and $t$.
For each $e=xy\in E(R^-)$, \eqref{eq:packing:ordinary-deletion}
gives $\sum_{u\in N_{H^-}(x)\cap N_{H^-}(y)}
|\mathcal S_{(R^-,H^-)}(e,u)|\ge(\beta-10C_{\rm stab}\xi)n^{k-1}$.
For each $v\in V$ and distinct $u,u'\in N_{H^-}(v)$, it gives
$|\mathcal T_{(R^-,H^-)}(v,u,u')|\ge(\beta-10C_{\rm stab}\xi)n^{r^2}$.
Since $10C_{\rm stab}\xi\le\beta/2$, both required lower bounds
hold with $\beta/2$ in place of $\beta$.
Let $\mathcal W^-:=\{W\in\mathcal W:E(W)\cap(E(J_R)\cup E(J_H))=\varnothing\}$,
the family $\mathcal W$ for $(R^-,H^-)$, and $w_0^-:=w_0|_{\mathcal W^-}$,
which satisfies the same coefficient bounds. By the first identity after
\eqref{eq:loads:ordinary-potential-transfers}, the loads of $w_0$ and $w_0^-$
at $e\in E(R^-)\cup E(H^-)$ are $\widehat L_e(R,H;w_0)$ and
$\widehat L_e(R^-,H^-;w_0)$. So \eqref{eq:packing:ordinary-deletion} puts
the loads of $w_0^-$ within $\varepsilon_*+10C_{\rm stab}\xi\le\varepsilon_W/2$ of
one.
Theorem~\ref{thm:pr:ordinary-wheel-weights}, with $R^-$, $H^-$, $w_0^-$,
$\beta/2$ and $\varepsilon_W/2$ playing the roles of $R$, $H$, $\omega_0$, $\gamma$ and
$\eta$, gives a weighting $w_{\rm ex}$ on $\mathcal W^-$ with load one on every rim
edge of $R^-$ and every spoke of $H^-$, and with
$w_{\rm ex}(W)\le2B_{\omega} n^{1-r}$. Extended by zero to all other
ordinary $r$-wheels in $(R^-,H^-)$, it is a fractional $r$-wheel
decomposition. Lemma~\ref{lem:four:wheel-rounding}, applied to this decomposition with $2B_{\omega}$, $2$ and $\gamma/2$
playing the roles of $C$, $C_V$ and $\gamma$, gives a packing
$\mathcal P\subseteq\mathcal W^-$ whose remainder in $(R^-,H^-)$ has maximum
degree at most $\gamma n/2$. Adding back $J_R\cup J_H$ contributes at most
$10\xi n\le\gamma n/2$, which proves \eqref{eq:packing:ordinary-output}.
\end{proof}

\subsection{Approximate marked wheel packings}

Here $\Delta_{\rm aux}$ and $\Delta_{\rm phys}$ are the maximum auxiliary
and physical incidence degrees of Section~\ref{subsec:pr:representations},
with $V^{\rm amb}=V$.

\begin{lemma}
\label{lem:new:relative-marked-packing}
Let $\alpha>0$, $0<p_{\rm rim}<1/2$, and
$0<p_*\le1$, $\beta,\omega_U,h_{\rm cut}'>0$ and $B_{\omega}>1$, and let
$0<\delta_{\rm cut}'<1/4$. Let
$c\ge\max\{8,c_0(\alpha,p_{\rm rim})\}$ be an integer, where $c_0$ is from
Theorem~\ref{thm:capacity:marked-numerical}. There are
$\varepsilon_0,\eta_0,\delta_0>0$ such that for every $\gamma>0$ there
is $\eta>0$ with the following property. For every integer $b\ge1$
there is $n_0\in\mathbb N$ such that the following holds for every
$n\ge n_0$ and every $p\in[p_{\rm rim},1/2)$.

Let $\delta_{\rm cut}:=\min\{\alpha/16,p/128\}$ and $h_{\rm cut}:=\alpha p/16$.
Let $\mathcal Q=(R^0,R^K,H^0,H^K)$ be a physically injective typed extended graph on $(V,U,\pi)$
(Definition~\ref{gls:physical-injectivity}),
where $\pi:V\to V$ is a permutation, $|V|=n$ and $\omega_Un\le|U|\le n$, with disjoint spoke types.
Let $R:=R^0\mathbin{\dot\cup} R^K$ and $H:=H^0\mathbin{\dot\cup} H^K$.
As in Definition~\ref{def:marked:common-paths}, let $\mathcal W(\mathcal Q)$ be the family of marked $c$-wheels $W(C,u)$ in $\mathcal Q$
such that $V(C)$ is $(b,\pi)$-separated.
Let $\varsigma_0,\varsigma_K\in[p_*,1]$ and $D_{\rm exc}\in\mathbb Z_{\ge0}$.
Assume that $(\mathcal Q,(\varsigma_j))$ satisfies the $(b,\pi)$-separated
marked weighting estimates of Definition~\ref{gls:marked-host-estimates}
with target rim degrees $pD$ and $pD/(c-1)$ for some
$D\in[n/2,2n]$, errors $(\varepsilon_0,\delta_0)$, extension coefficient
$2\beta$, two-step neighborhood coefficient $2\alpha p^2$, cut parameters
$(\delta_{\rm cut},2h_{\rm cut})$ and exception bound $D_{\rm exc}$.
Let $\omega_0:\mathcal W(\mathcal Q)\to\mathbb R_{\ge0}$ satisfy
\begin{equation*}
B_{\omega}^{-1}n^{1-c}\le\omega_0(W(C,u))\le B_{\omega}n^{1-c}
 \quad(W(C,u)\in\mathcal W(\mathcal Q)),\qquad
 L_{\omega_0}(e)=1\pm \eta_0\quad(e\in E_{\rm phys}(\mathcal Q)).
\end{equation*}
Assume $D_{\rm exc}/n+1/|U|\le\delta_0$.
In addition to the $(\delta_{\rm cut},2h_{\rm cut})$ cut bound on the bipartite representation of $R^0$ above, assume that, for each $j\in\{0,K\}$, the bipartite representation of $R^j$ and the spoke graph $H^j$ both satisfy the
$(\delta_{\rm cut}',h_{\rm cut}')$ large-cut condition \eqref{eq:cuts:large}.
Suppose also that
\begin{equation*}
\begin{aligned}
 d_R^+(v)&=d_H(v)\pm\eta n,\quad d_R^-(v)=d_H(v)\pm\eta n &&(v\in V),\\
 d_{R^K}^-(v)&=d_{H^K}(v)\pm\eta n &&(v\in V),\\
 d_{H^0}(u)&=(c-1)d_{H^K}(u)\pm\eta n &&(u\in U).
\end{aligned}
\end{equation*}
Then there is a packing $\mathcal P\subseteq\mathcal W(\mathcal Q)$
such that the physical edge sets $E_{\rm phys}(W(C,u))$, $W(C,u)\in\mathcal P$,
are pairwise disjoint.
Deleting the typed arcs and spokes of these wheels from $\mathcal Q$
leaves a remainder ${L:=\mathcal Q-\bigcup_{W(C,u)\in\mathcal P}E(W(C,u))}$ satisfying
\begin{equation}
 \Delta_{\rm aux}(L)\le\gamma n,\qquad
 \Delta_{\rm phys}(L)\le\gamma n.
 \label{eq:packing:marked-output}
\end{equation}
\end{lemma}
In Lemmas~\ref{lem:new:relative-ordinary-packing}
and~\ref{lem:new:relative-marked-packing}, after the parameters at the start
of each statement are fixed, the quantifiers occur in the following order.
\begin{center}
\begin{tabular}{l|c|c}
 & Lemma~\ref{lem:new:relative-ordinary-packing}
 & Lemma~\ref{lem:new:relative-marked-packing}\\\hline
initial load and weighting-estimate errors
 & $\exists\,\varepsilon_*>0$
 & $\exists\,\varepsilon_0,\eta_0,\delta_0>0$\\
remainder bound
 & $\forall\,\gamma>0$
 & $\forall\,\gamma>0$\\
errors in the degree identities
 & $\exists\,\eta>0$
 & $\exists\,\eta>0$\\
separation within each rim
 & --
 & $\forall\,b\in\mathbb N_{\ge1}$\\
order threshold
 & $\exists\,n_0\in\mathbb N$
 & $\exists\,n_0\in\mathbb N$
\end{tabular}
\end{center}
In Lemma~\ref{lem:new:relative-marked-packing}, the same $n_0$ works for every
$p\in[p_{\rm rim},1/2)$.

The proof follows that of Lemma~\ref{lem:new:relative-ordinary-packing}, with $\delta_{\rm cut}'$ and $h_{\rm cut}'$ playing the roles of the cut parameters $\delta_{\rm cut}$ and $h_{\rm cut}$ of that lemma.

\begin{proof}
Let $\varepsilon_*,\eta_*,\delta_*$ be the constants of
Theorem~\ref{thm:weights:marked-numerical}, let
$C_{\rm stab}=C_{\rm stab}(c,B_{\omega})$ be the constant of
Lemma~\ref{lem:completion:marked-wheel-changes}, and let $K_{\rm cd}$ be the
constant of Lemma~\ref{lem:pr:wheel-codegrees} with $\{c\}$ and $2B_{\omega}$
playing the roles of $\mathcal L$ and $A_c$. Set
$C_{\rm sp}:=3/(\omega_Up_*^2)$. We choose
\begin{equation*}
 0<\varepsilon_0,\eta_0,\delta_0
 \ll\varepsilon_*,\eta_*,\delta_*,\alpha,p_{\rm rim},p_*,\beta,
 1/B_{\omega},\omega_U,h_{\rm cut}',\delta_{\rm cut}',1/C_{\rm stab},1/c.
\end{equation*}
For each $\gamma>0$, we choose $\eta,\xi>0$ with
\begin{equation*}
 0<\eta\ll\xi\ll\gamma,\varepsilon_0.
\end{equation*}
For each integer $b\ge1$, we take $n$ sufficiently large in terms of
$b$ and the constants in the two preceding hierarchies.

\paragraph{Step 1: Exact marked degree identities.}
We apply Lemma~\ref{lem:four:typed-correction} to $\mathcal Q$ with
$\omega_U$, $h_{\rm cut}'$ and $\delta_{\rm cut}'$ playing the roles of $\omega$, $h$ and
$\delta_0$ and with empty forbidden subgraphs. Let $J$ be the
disjoint union of the four deletion sets it gives. Then $\mathcal Q-J$ is
marked $c$-wheel-divisible and $\Delta_{\rm aux}(J)\le100c\xi n$, so
$\Delta_{\rm phys}(J)\le200c\xi n$ by \eqref{eq:physical:degree-comparison}.
By the hierarchy, $\Delta_*(J)\le\min\{\varepsilon_0,\gamma/2\}n$.

\paragraph{Step 2: Estimates for the remaining graph.}
Let $\mathcal Q^-:=\mathcal Q-J$, with rim graphs $(R^j)^-$ and spoke graphs
$(H^j)^-$, and $t:=\Delta_*(J)/n\le\varepsilon_0$. Let
$R^-:=(R^0)^-\mathbin{\dot\cup}(R^K)^-$, and let $\omega_0^-$ be the restriction of
$\omega_0$ to $\mathcal W(\mathcal Q^-)$, the family of marked $c$-wheels $W(C,u)$ in $\mathcal Q^-$
such that $V(C)$ is $(b,\pi)$-separated. We verify the remaining
hypotheses of Theorem~\ref{thm:weights:marked-numerical} for $\mathcal Q^-$.
\startlocalclaims
Every arc $e$ of $R$ is a typed arc, so its auxiliary endpoints are distinct and
$|\operatorname{phys}(e)|=2$. Thus $P:=(V,\operatorname{phys}(E(R)))$ is a
simple graph. Let $\mathcal W_0$ be the family of all $(b,\pi)$-separated
marked $c$-wheels whose physical rim edges are distinct, loopless and
contained in $P$. We extend $\omega_0$ by zero from $\mathcal W(\mathcal Q)$
to $\mathcal W_0$, and evaluate potential loads in $\mathcal Q$ and
$\mathcal Q^-$ with this extension.
Lemma~\ref{lem:completion:marked-wheel-changes},
with $tn$ playing the role of $t$, and monotonicity give
\begin{equation*}
\begin{aligned}
 0&\le |\mathcal C(u,u';\mathcal Q)|-|\mathcal C(u,u';\mathcal Q^-)|
       \le C_{\rm stab}t n^c
       &&(u\ne u'\in U),\\
 0&\le |\mathcal F_j(v,v';u,u';\mathcal Q)|
       -|\mathcal F_j(v,v';u,u';\mathcal Q^-)|\le C_{\rm stab}t n^{c-1}
       &&(v\ne v'\in V,\ u\ne u'\in U,\ j\in\{0,K\}),\\
 0&\le L_{\omega_0}(e)-L_{\omega_0^-}(e)\le C_{\rm stab}t
       &&(e\in E_{\rm phys}(\mathcal Q^-)).
\end{aligned}
\end{equation*}
For $e\in E_{\rm phys}(\mathcal Q^-)$,
let $\widehat e$ be the unique typed arc or spoke of $\mathcal Q^-$ with physical image $e$, given by physical
injectivity or, for a spoke, by the disjoint spoke types. A wheel in
$\mathcal Q$ has $e$ as a physical edge exactly when it contains
$\widehat e$. As $\widehat e\in E(\mathcal Q^-)$ and $\omega_0$ vanishes
outside $\mathcal W(\mathcal Q)$, the potential loads of $\widehat e$ in
$\mathcal Q$ and $\mathcal Q^-$ are therefore $L_{\omega_0}(e)$ and
$L_{\omega_0^-}(e)$.
Each degree decreases by at most $tn$. A vertex $z$ leaves
$N_{R^0}^+(x)\cap N_{R^0}^-(y)$ only if $J$ contains the type-$0$ arc
$x\to z$ or $z\to y$, so this intersection loses at most $2tn$ vertices.
For $C'\in\mathcal C^K_{c,b}(R^-)$, the lost compatible hubs lie in
$\bigcup_{v\in V(C')} \{u\in U:(v,u,t_{C'}(v))\in J\}$, so
$|U_{C'}(\mathcal Q)|-|U_{C'}(\mathcal Q^-)|\le ctn$.

For $j\in\{0,K\}$, $S\subseteq U$ with $1\le|S|\le3$ and $x,y\in V$,
deleting $J$ removes at most $|S|tn\le3tn$ vertices from
$\bigcap_{u\in S}N_{H^j}(u)$ and at most $2tn$ from
$N_{H^j}(x)\cap N_{H^j}(y)$. As $p_*^2\omega_Un\le\varsigma_j^2|U|\le n$,
these losses are at most $C_{\rm sp}tn$ and $C_{\rm sp}t\varsigma_j^2|U|$,
respectively. So the spoke intersection estimates in \ref{item:mw:spokes} hold
for $(H^0)^-,(H^K)^-$ with densities $\varsigma_0,\varsigma_K$, error
$\delta_0+C_{\rm sp}t$ and the same exception sets $E_x^j$, for any choice of sets $E_x^j$ that witness \ref{item:mw:spokes} for $H^0,H^K$.
Since $t\le\varepsilon_0$, the hierarchy and the preceding load, degree
and configuration bounds give
\begin{equation*}
\begin{gathered}
 |d^\pm_{(R^0)^-}(v)-pD|\le(\varepsilon_0+t)n\le\varepsilon_*n,\qquad
 |d^\pm_{(R^K)^-}(v)-pD/(c-1)|\le\varepsilon_*n,\\
 |L_{\omega_0^-}(e)-1|\le\eta_0+C_{\rm stab}t\le\eta_*,
 \qquad
 |U_C(\mathcal Q^-)|\ge(2\beta-ct)n\ge\beta n,\\
 |\mathcal C(u,u';\mathcal Q^-)|\ge(2\beta-C_{\rm stab}t)n^c\ge\beta n^c,\qquad
 |\mathcal F_j(v,v';u,u';\mathcal Q^-)|\ge(2\beta-C_{\rm stab}t)n^{c-1}\ge\beta n^{c-1},
\end{gathered}
\end{equation*}
for $v\in V$, $e\in E_{\rm phys}(\mathcal Q^-)$, $C\in\mathcal C^K_{c,b}(R^-)$ and
$u\ne u'\in U$, where the path bound is for $j\in\{0,K\}$ and distinct
$v,v'\in V$ with $vu,v'u,vu',v'u'\in E((H^j)^-)$. With $\delta_0+C_{\rm sp}t$ playing the role of $\delta$, the sum in
\eqref{eq:marked:spoke-budget} is at most $2\delta_0+C_{\rm sp}t\le\delta_*$, as
$D_{\rm exc}/n+1/|U|\le\delta_0$. Also
\begin{equation*}
 |N^+_{(R^0)^-}(x)\cap N^-_{(R^0)^-}(y)|
 \ge(2\alpha p^2-2t)n\ge\alpha p^2n\quad(x\ne y).
\end{equation*}
As $h_{\rm cut}=\alpha p/16$ and $p\ge p_{\rm rim}$, the hierarchy gives
$2h_{\rm cut}-t\ge h_{\rm cut}$. The arcs of type $0$ in $J$ have in- and
outdegrees at most $tn$, so Lemma~\ref{lem:pr:cut-stability}, with $\delta_{\rm cut}$,
$2h_{\rm cut}$ and $tn$ playing the roles of $\delta$, $h$ and $b$, shows that
$D_{(R^0)^-}$ satisfies the $(\delta_{\rm cut},2h_{\rm cut}-t)$ large-cut condition. Deleting
$J$ keeps the hub set $U$, which is nonempty as $\omega_Un\le|U|$, and it
preserves the disjointness of the two spoke types and the injectivity of
$\operatorname{phys}$ on the remaining rim arcs. Step~1 gives
\eqref{eq:marked:exact-degrees}.

\paragraph{Step 3: A fractional marked wheel decomposition.}
By Steps 1 and 2, and as $\omega_0^-$ satisfies the coefficient bounds of
$\omega_0$, Theorem~\ref{thm:weights:marked-numerical} with $\mathcal Q^-$,
$\omega_0^-$ and $\delta_0+C_{\rm sp}t$ playing the roles of $\mathcal Q$,
$\omega_0$ and $\delta$ gives a fractional marked $c$-wheel decomposition
$\omega_{\rm ex}$ of $\mathcal Q^-$ with positive weights at most
$2B_{\omega}n^{1-c}$.

\paragraph{Step 4: Bounding the auxiliary and physical remainder degrees.}
Let $\mathcal H$ be the hypergraph with
\begin{equation*}
 V(\mathcal H):=E_{\rm phys}(\mathcal Q^-),\qquad
 E(\mathcal H):=\mathcal W(\mathcal Q^-),\qquad
 \iota_{\mathcal H}(W(C,u)):=E_{\rm phys}(W(C,u)).
\end{equation*}
Every edge has size $2c$, and $\omega_{\rm ex}$ is a
perfect fractional matching of $\mathcal H$. Index each wheel by its
directed tuple, starting at the marked head, together with its hub.
Lemma~\ref{lem:pr:wheel-codegrees}, applied to these indices with
$(V,\operatorname{phys}(E(R^-)))$, $U$, $\{c\}$, $2B_{\omega}$ and $\omega_{\rm ex}$
playing the roles of $P$, $U$, $\mathcal L$, $A_c$ and $\Omega$, bounds the weighted
codegrees of $\mathcal H$ by $K_{\rm cd}/n$. For $z\in V\mathbin{\dot\cup} U$, let
$S_z:=\{f\in E_{\rm phys}(\mathcal Q^-):z\in f\}$. As $|V|=n$ and $|U|\le n$,
each $S_z$ has fewer than $2n$ elements. We apply
the weighted hypergraph matching lemma (Lemma~\ref{lem:new:weighted-resource-matching}) with $2c$, $3$, $K_{\rm cd}$,
$\gamma/4$ and $\gamma/8$ playing the roles of $r$, $B$, $C_{\rm cg}$, $a$ and
$\gamma$, with no functions $g$, and with the sets $S_z$ of size at least
$\gamma n/4$. This is possible, since $n$ is sufficiently large and there are
at most $2n\le n^3$ such sets, each of size less than $2n$, and at most
$\binom n2+n^2\le n^3$ vertices of $\mathcal H$. The resulting matching is a
wheel packing $\mathcal P$ whose physical edge sets are pairwise disjoint. It
leaves at most $(\gamma/8)\cdot2n=\gamma n/4$ elements of each such $S_z$
uncovered, and every other $S_z$ has fewer than $\gamma n/4$ elements. Let
$L^-:=\mathcal Q^--\bigcup_{W(C,u)\in\mathcal P}E(W(C,u))$. As every arc has a
physical image with two elements (Step~2), physical injectivity and the
simplicity of $H$ show that the number of uncovered elements of $S_z$ is
$d_{\rm phys}(z;L^-)$. Hence $\Delta_{\rm phys}(L^-)\le\gamma n/4$, and
\eqref{eq:physical:degree-comparison} and the two sentences after it give
$\Delta_{\rm aux}(L^-)\le\Delta_*(L^-)\le2\Delta_{\rm phys}(L^-)\le\gamma n/2$.
The remainder $L$ in $\mathcal Q$ is the disjoint union of $J$ and $L^-$, and
$\Delta_*(J)\le\gamma n/2$ by Step~1. So $\Delta_{\rm aux}(L)\le\gamma n$ and
$\Delta_{\rm phys}(L)\le3\gamma n/4$, which proves
\eqref{eq:packing:marked-output}.
\end{proof}

\part{Covering edges and constructing absorbers}
\label{part:covering-absorbers}

This part supplies the subgraphs that cover boundary edges in the
cover-down steps and the bounded absorbers for the terminal step, both used
in Part~\ref{part:completion}. Its main new ingredient is a cycle-factor
lemma with absorbers (Lemma~\ref{lem:simp:profile-factor}). From this lemma,
Lemma~\ref{lem:new:bernoulli-factor} obtains, with high probability, factors in
sampled graphs of small density after any small change to the sampled set that
keeps the necessary size conditions, avoiding any given graph of physical edges
with small maximum degree. The theorem of
K\"uhn and Osthus~\cite{KuhnOsthus2009Packings} does not apply in such
graphs. In the third author's thesis~\cite{Oviedo2024Thesis}, the cycle
factors needed at hubs lie in dense graphs, where that theorem applies directly.
For a bounded set $Z$ whose
class sizes are the prescribed ones multiplied by a common integer $z\ge0$,
Theorem~\ref{thm:simp:profile-finite-cleanup}
uses Lemma~\ref{lem:simp:profile-factor} to obtain a bounded set $S$ disjoint from $Z$ and cycle factors on $S$ and
$S\cup Z$ with disjoint auxiliary edge sets. These factors are used to
construct transformers in Theorems~\ref{thm:new:ordinary-relative-absorber}
and~\ref{thm:new:marked-relative-absorber}, which provide wheel absorbers for
the terminal remainders, that is, for the divisible extended subgraphs of the
random completion subgraph on the last level of the vortex (Definition~\ref{gls:vortex}
and Section~\ref{sec:completion:proof}).
For ordinary wheels, the transformers follow the construction in the third
author's thesis~\cite[Section~2.8]{Oviedo2024Thesis}, with
Theorem~\ref{thm:simp:profile-finite-cleanup} supplying the cycle factors at
pairs of hubs.

Sections~\ref{sec:new:hub-factors}--\ref{sec:local:wheel-factors-extensions}
provide the hub factors and endpoint assignments used to cover
boundary edges in the cover-down steps, and
Lemma~\ref{lem:new:bounded-degree-selection} selects them with disjoint edge
sets. Theorem~\ref{thm:new:fresh-candidacy} supplies degree and cut bounds in
a bipartite graph after sampling, small changes to both parts and deletion of
a subgraph of small maximum degree. Two results also serve absorption:
Lemma~\ref{lem:local:marked-hub-absorbers} in the marked absorber
construction, and Lemma~\ref{lem:completion:ordinary-local-factor}, whose
estimates give the cycle weights and absorber counts for pairs of hubs required
by Theorem~\ref{thm:new:ordinary-relative-absorber} in
Section~\ref{sec:completion:proof}.

\section{Simultaneous selection of factors}\label{sec:selection}

We select edge-disjoint subgraphs on prescribed, possibly overlapping
vertex sets. At each step we fix a family of edge-disjoint candidates of bounded maximum degree and choose one uniformly at random. Since any two of the sets meet in few vertices,
few of the candidates at one step contain an edge from a given vertex into a
later set. So, as each vertex lies in few of the sets, with high probability
the earlier choices induce a graph of small maximum degree on each later
set, and this keeps candidates available at every step.

The argument extends the sequential selection of $K_r$-factors of Barber, K\"uhn, Lo and
Osthus~\cite[Lemma~10.7]{BKLO2016} and of perfect matchings of Barber, Glock, K\"uhn, Lo,
Montgomery and Osthus~\cite[Lemma~3.10]{BarberEtAl2020Minimalist} to families of
subgraphs of bounded maximum degree. A robust supply of candidates, verified
in each application, replaces their minimum degree conditions. The third
author's thesis~\cite[Section~2.6]{Oviedo2024Thesis} selects edge-disjoint
$C_r$-factors in this way under a minimum degree condition.

\begin{lemma}
\label{lem:new:bounded-degree-selection}
Let $D_0\ge1$ be an integer, and let $p>0$.
There is $n_0=n_0(D_0,p)$ such that the following holds for all integers $n\ge n_0$ and $N\ge0$.
Let $G$ be an $n$-vertex graph, let $S_1,\ldots,S_N\subseteq V(G)$, and let
$t:=\lceil4p^{3/2}n\rceil$. Suppose
\begin{equation*}
 |S_i\cap S_j|\le p^2n\quad(i\ne j),\qquad
 |\{i\in[N]:v\in S_i\}|\le pn\quad(v\in V(G)).
\end{equation*}
For each $i\in[N]$, let $\mathcal F_i$ be a family of subgraphs of $G[S_i]$.
Suppose that, for every $i\in[N]$ and every $J\subseteq G[S_i]$
with $\Delta(J)\le D_0p^{3/2}n$, the graph $G[S_i]-J$ contains
$t$ edge-disjoint members of $\mathcal F_i$, each of maximum degree
at most $D_0$.
Then there are pairwise edge-disjoint $F_i\in\mathcal F_i$ with
$\Delta(F_i)\le D_0$ for every $i\in[N]$ and
$\Delta(\bigcup_{i=1}^N F_i)\le D_0pn$.
\end{lemma}
\begin{proof}
At step $i$, let $H_i$ be the union of the subgraphs selected
so far. If $\Delta(H_i[S_i])\le D_0p^{3/2}n$, we fix $t$ edge-disjoint
members of $\mathcal F_i$ in $G[S_i]-H_i$, each of maximum degree at most
$D_0$, and select one of them uniformly at random. Otherwise we select the
empty graph. Let $\mathbf F_j$ be the tuple of subgraphs selected in the
first $j$ steps.

Fix $i$ and $v\in S_i$, and let $I_i(v):=\{j<i:v\in S_j\}$.
For $j\in I_i(v)$, let $Y_j$ indicate that the subgraph selected
at step $j$ uses an edge from $v$ to $S_i\cap S_j$.
At most $p^2n$ edges go from $v$ to $S_i\cap S_j$, and the $t$ candidates
are edge-disjoint, so at most $p^2n$ of them contain such an edge. Hence,
for every history,
\begin{equation*}
 \Pr(Y_j=1\mid\mathbf F_{j-1})\le p^2n/t\le\sqrt p/4.
\end{equation*}
Set $s:=p^{3/2}n$. Then $\mathbb E(4^{Y_j}\mid\mathbf F_{j-1})\le1+3\sqrt p/4$,
and taking conditional expectations successively over $j\in I_i(v)$, with
$|I_i(v)|\le pn$, gives
\begin{equation*}
 \mathbb E\,4^{\sum_{j\in I_i(v)}Y_j}\le\exp(3s/4),\qquad
 \Pr\left(\sum_{j\in I_i(v)}Y_j>s\right)
 \le\exp\bigl(- (\log4-3/4)s\bigr).
\end{equation*}
This does not need the $Y_j$ to be independent
(cf.\ \cite[Fact~3.9]{BarberEtAl2020Minimalist}).
Each selected subgraph has maximum degree at most $D_0$, so
$d_{H_i[S_i]}(v)\le D_0\sum_{j\in I_i(v)}Y_j$. As there are at most $pn^2$
pairs $(i,v)$ with $v\in S_i$,
\begin{equation*}
 \Pr\left(\exists i:\Delta(H_i[S_i])>D_0p^{3/2}n\right)
 \le pn^2e^{-(\log4-3/4)p^{3/2}n}<1
\end{equation*}
for sufficiently large $n$. In an outcome outside this event, every step
selects a member of its family $\mathcal F_i$, the selected subgraphs are
pairwise edge-disjoint, and, as each vertex lies in at most $pn$ of the sets
$S_i$, their union has maximum degree at most $D_0pn$.
\end{proof}

\section{Cycle factors with prescribed class sizes}

We prove Lemma~\ref{lem:simp:profile-factor}, a cycle-factor lemma that
applies to untyped cycles, part-respecting cycles and the auxiliary rims of
marked wheels. Its hypotheses include a weighting of the cycles with vertex sums
close to one and many absorbers for every possible root set $X$, a set with
the prescribed class sizes
(Definition~\ref{def:cycle:weight-absorber-estimates}). An absorber for $X$
embeds a template, which records a cycle factor on $c^2$ further vertices
and a cycle factor on these vertices together with $X$
(Definition~\ref{gls:cycle-factor-absorber-templates}). The proof first chooses uniformly at random
$\lfloor\rho k\rfloor$ disjoint blocks, for a small constant $\rho>0$, each with
$ca_i$ vertices in $V_i$ for every $i$. The absorbing set $A_0$ is the union of
the blocks that form the further vertices of an absorber for some root set.
Outside $A_0$, Lemma~\ref{lem:simp:profile-marginals}
corrects the weighting to exact vertex sums, and
the weighted hypergraph matching lemma (Lemma~\ref{lem:new:weighted-resource-matching}) rounds it to disjoint cycles
that cover all but a few vertices. These vertices are absorbed into $A_0$.
In Lemma~\ref{lem:simp:profile-factor}, the scale $k$ is the number of cycles in the factor.

\begin{definition}[Absorber templates with prescribed class sizes]\label{gls:cycle-factor-absorber-templates}
Let $s,a_1,\ldots,a_s$ be positive integers, and let
$c:=\sum_i a_i\ge3$ and $h:=c^2$.
An \emph{absorber template with class sizes $(a_1,\ldots,a_s)$}
is a triple $T=(\kappa_T,\mathcal M_0^T,\mathcal M_1^T)$, where
$\kappa_T:[h+c]\to[s]$ is a class map and
$\mathcal M_0^T,\mathcal M_1^T$ are cycle factors on $[h],[h+c]$,
respectively, regarded as families of their component cycles, such that
\begin{equation*}
 |V(D)\cap\kappa_T^{-1}(i)|=a_i
 \quad(i\in[s],\ D\in\mathcal M_0^T\cup\mathcal M_1^T),
 \qquad |V(D)\cap R_T|\le1\quad(D\in\mathcal M_1^T),
\end{equation*}
where $R_T:=[h+c]\setminus[h]$. The component cycles of $\mathcal M_0^T$ and
$\mathcal M_1^T$ carry any prescribed directions and edge types.
\end{definition}
Every cycle of a template has $c$ vertices, so the two factors have $c$ and
$c+1$ cycles, respectively. Hence $|[h]\cap\kappa_T^{-1}(i)|=ca_i$ and
$|R_T\cap\kappa_T^{-1}(i)|=a_i$ for all $i\in[s]$.

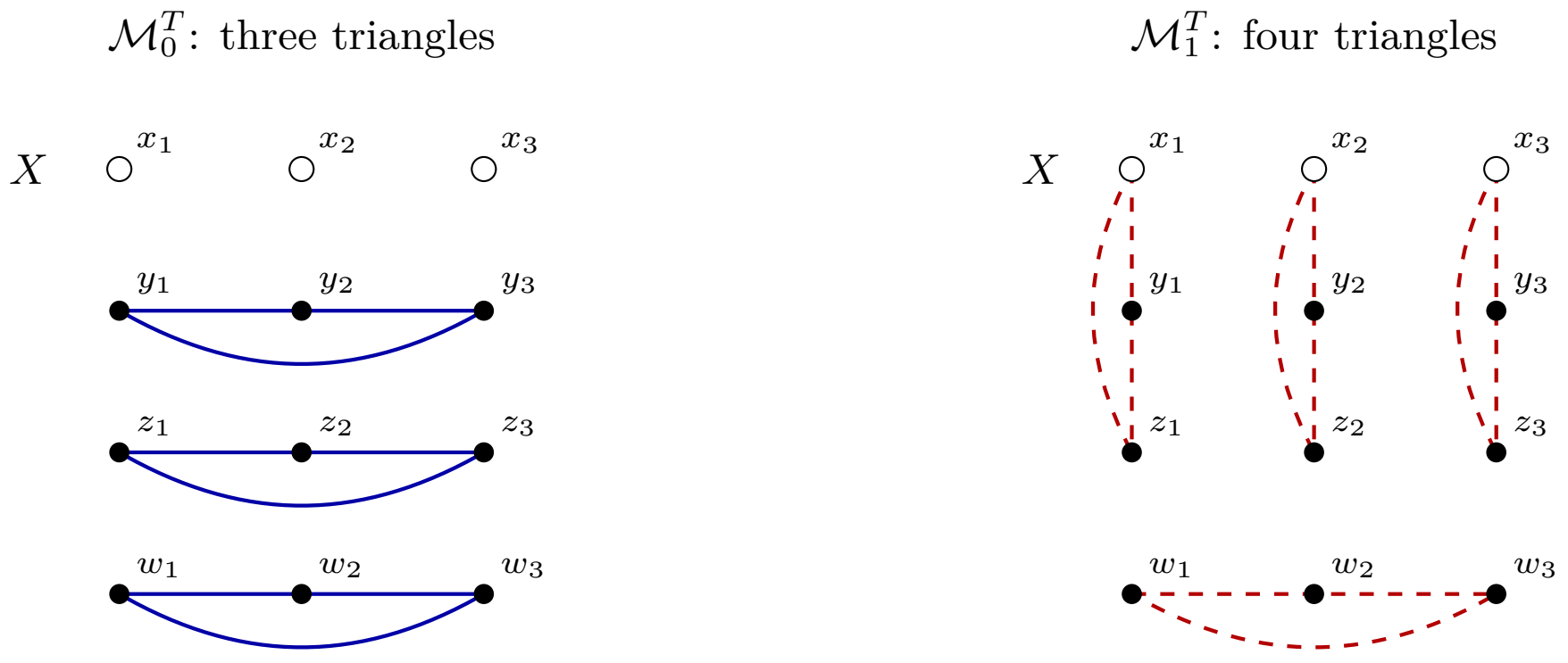
\begin{figure}[htbp]
\centering
\begin{tikzpicture}[x=1cm,y=1cm,font=\small,>=stealth,
 dot/.style={circle,fill=black,inner sep=1.5pt},
 first/.style={blue!65!black,thick},
 second/.style={red!70!black,thick,dashed},
 shared/.style={green!35!black,very thick},
 spoke/.style={black!45,thin},
 tag/.style={fill=white,inner sep=1pt,font=\scriptsize}]
\begin{scope}[shift={(0,0)}]
\coordinate (p00) at (0.0,0);
\coordinate (p01) at (1.35,0);
\coordinate (p02) at (2.7,0);
\coordinate (p10) at (0.0,-1.05);
\coordinate (p11) at (1.35,-1.05);
\coordinate (p12) at (2.7,-1.05);
\coordinate (p20) at (0.0,-2.1);
\coordinate (p21) at (1.35,-2.1);
\coordinate (p22) at (2.7,-2.1);
\coordinate (p30) at (0.0,-3.15);
\coordinate (p31) at (1.35,-3.15);
\coordinate (p32) at (2.7,-3.15);
\draw[first] (p10)--(p11)--(p12) to[bend left=30] (p10);
\draw[first] (p20)--(p21)--(p22) to[bend left=30] (p20);
\draw[first] (p30)--(p31)--(p32) to[bend left=30] (p30);
\node[circle,draw,fill=white,inner sep=1.8pt] at (p00) {};\node[font=\scriptsize,above right] at (p00) {$ x_1 $};
\node[circle,draw,fill=white,inner sep=1.8pt] at (p01) {};\node[font=\scriptsize,above right] at (p01) {$ x_2 $};
\node[circle,draw,fill=white,inner sep=1.8pt] at (p02) {};\node[font=\scriptsize,above right] at (p02) {$ x_3 $};
\node[dot] at (p10) {};\node[font=\scriptsize,above right] at (p10) {$ y_1 $};
\node[dot] at (p11) {};\node[font=\scriptsize,above right] at (p11) {$ y_2 $};
\node[dot] at (p12) {};\node[font=\scriptsize,above right] at (p12) {$ y_3 $};
\node[dot] at (p20) {};\node[font=\scriptsize,above right] at (p20) {$ z_1 $};
\node[dot] at (p21) {};\node[font=\scriptsize,above right] at (p21) {$ z_2 $};
\node[dot] at (p22) {};\node[font=\scriptsize,above right] at (p22) {$ z_3 $};
\node[dot] at (p30) {};\node[font=\scriptsize,above right] at (p30) {$ w_1 $};
\node[dot] at (p31) {};\node[font=\scriptsize,above right] at (p31) {$ w_2 $};
\node[dot] at (p32) {};\node[font=\scriptsize,above right] at (p32) {$ w_3 $};
\node[anchor=east] at (-.4,0) {$X$};
\node at (1.35,1) {$\mathcal M_0^T$: three triangles};
\end{scope}
\begin{scope}[shift={(7.5,0)}]
\coordinate (p00) at (0.0,0);
\coordinate (p01) at (1.35,0);
\coordinate (p02) at (2.7,0);
\coordinate (p10) at (0.0,-1.05);
\coordinate (p11) at (1.35,-1.05);
\coordinate (p12) at (2.7,-1.05);
\coordinate (p20) at (0.0,-2.1);
\coordinate (p21) at (1.35,-2.1);
\coordinate (p22) at (2.7,-2.1);
\coordinate (p30) at (0.0,-3.15);
\coordinate (p31) at (1.35,-3.15);
\coordinate (p32) at (2.7,-3.15);
\draw[second] (p00)--(p10)--(p20) to[bend left=28] (p00);
\draw[second] (p01)--(p11)--(p21) to[bend left=28] (p01);
\draw[second] (p02)--(p12)--(p22) to[bend left=28] (p02);
\draw[second] (p30)--(p31)--(p32) to[bend left=30] (p30);
\node[circle,draw,fill=white,inner sep=1.8pt] at (p00) {};\node[font=\scriptsize,above right] at (p00) {$ x_1 $};
\node[circle,draw,fill=white,inner sep=1.8pt] at (p01) {};\node[font=\scriptsize,above right] at (p01) {$ x_2 $};
\node[circle,draw,fill=white,inner sep=1.8pt] at (p02) {};\node[font=\scriptsize,above right] at (p02) {$ x_3 $};
\node[dot] at (p10) {};\node[font=\scriptsize,above right] at (p10) {$ y_1 $};
\node[dot] at (p11) {};\node[font=\scriptsize,above right] at (p11) {$ y_2 $};
\node[dot] at (p12) {};\node[font=\scriptsize,above right] at (p12) {$ y_3 $};
\node[dot] at (p20) {};\node[font=\scriptsize,above right] at (p20) {$ z_1 $};
\node[dot] at (p21) {};\node[font=\scriptsize,above right] at (p21) {$ z_2 $};
\node[dot] at (p22) {};\node[font=\scriptsize,above right] at (p22) {$ z_3 $};
\node[dot] at (p30) {};\node[font=\scriptsize,above right] at (p30) {$ w_1 $};
\node[dot] at (p31) {};\node[font=\scriptsize,above right] at (p31) {$ w_2 $};
\node[dot] at (p32) {};\node[font=\scriptsize,above right] at (p32) {$ w_3 $};
\node[anchor=east] at (-.4,0) {$X$};
\node at (1.35,1) {$\mathcal M_1^T$: four triangles};
\end{scope}

\end{tikzpicture}
\caption{A one-class absorber template for $c=3$. The vertices of $R_T$ are
named by their images $x_1,x_2,x_3$ in a labeled absorber for
$X=\{x_1,x_2,x_3\}$.
The left factor covers the nine additional vertices, and the right factor
covers them together with $X$.
Every triangle on the right contains at most one root.}
\label{fig:factors:vertex-absorber-template}
\end{figure}

Figure~\ref{fig:factors:vertex-absorber-template} gives a one-class
example with $c=3$.

\paragraph{Labeled absorbers.}
Let\phantomsection\label{gls:labeled-embeddings-of-absorber-templates} $V_1,\ldots,V_s$ be disjoint finite sets, and let $\mathcal C$
be a finite indexed family of cycles on their union, each meeting
$V_i$ in $a_i$ vertices. Let $\mathcal T$ be a finite family of
absorber templates with these class sizes. Let $\mathbf a:=(a_1,\ldots,a_s)$ and
\begin{equation*}
 \mathcal R_{\mathbf a}:=\{X\subseteq\textstyle\bigcup_iV_i:
                    |X\cap V_i|=a_i\ (i\in[s])\}.
\end{equation*}
For $X\in\mathcal R_{\mathbf a}$, let
$\mathcal A_{\mathcal C}^{\mathcal T}(X)$ consist of tuples
$(T,f,(C_{j,D})_{j\in\{0,1\},\,D\in\mathcal M_j^T})$ with
$T\in\mathcal T$ and
\begin{equation*}
 f:[h+c]\hookrightarrow\bigcup_iV_i,\qquad f(R_T)=X,
 \qquad f(v)\in V_{\kappa_T(v)}\quad(v\in[h+c]),
\end{equation*}
where, for $j\in\{0,1\}$ and $D\in\mathcal M_j^T$,
\begin{equation*}
 C_{j,D}\in\mathcal C,\qquad
 V(C_{j,D})=f(V(D)),\qquad E(C_{j,D})=f(E(D)).
\end{equation*}
The edge equality preserves all prescribed directions and types.
We call these tuples \emph{labeled absorbers} for $X$. The roots of such a tuple are the vertices of $X=f(R_T)$, and its free vertices are those of $f([h])$.
The pairs $(0,D)$ and $(1,D)$ are distinct indices even if
$D\in\mathcal M_0^T\cap\mathcal M_1^T$, and then $C_{0,D}$ and $C_{1,D}$ may
be the same member of $\mathcal C$. Two labeled absorbers are distinct if
their templates, maps $f$ or chosen members $C_{j,D}$ differ, even when
they determine the same graph.
A factor on $S$ is a subfamily $\mathcal F\subseteq\mathcal C$ with
$S=\mathop{\dot\bigcup}_{C\in\mathcal F}V(C)$. Thus a labeled absorber for $X$
contains factors on $f([h])$ and $f([h])\mathbin{\dot\cup} X$.

\Needspace{8\baselineskip}
\begin{definition}[Cycle weight and absorber estimates]\label{gls:cycle-weight-and-absorber-estimates}
\label{def:cycle:weight-absorber-estimates}
Let $V_1,\ldots,V_s$ be disjoint finite sets, let $a_1,\ldots,a_s$
be positive integers with $c:=\sum_i a_i\ge3$, and let $\mathcal C$
be a finite indexed family of $c$-cycles on $\bigcup_iV_i$, each meeting $V_i$ in $a_i$ vertices.
Let $\mathbf a:=(a_1,\ldots,a_s)$ and let $\mathcal T$ be a fixed finite family
of absorber templates with these class sizes. Let $m,a_{\rm abs}>0$, $B_{\omega}>1$ and $\eta\ge0$.
A weighting $\phi:\mathcal C\to\mathbb R_{\ge0}$ has
\emph{cycle weight and absorber estimates at scale $m$}, with
error $\eta$, coefficient bound $B_{\omega}$ and absorber coefficient
$a_{\rm abs}$, for $\mathcal T$, if the individual cycle weights, their sums
at vertices, and the numbers of labeled absorbers satisfy
\begin{align*}
B_{\omega}^{-1}m^{1-c}\le\phi(C)&\le B_{\omega}m^{1-c} &&(C\in\mathcal C),
 \\
 \sum_{C\in\mathcal C:v\in V(C)}\phi(C)&=1\pm \eta
 &&(v\in\textstyle\bigcup_iV_i),
 \\
 |\mathcal A_{\mathcal C}^{\mathcal T}(X)|&\ge a_{\rm abs}m^{c^2}
 &&(X\in\mathcal R_{\mathbf a}).
\end{align*}
\end{definition}

If $0<\lambda_0\le1$ and $\lambda_0m\le k\le m$, the three
inequalities in Definition~\ref{def:cycle:weight-absorber-estimates}
also hold at scale $k$, with coefficient bound
$B_{\omega}\lambda_0^{1-c}$ and with the same error and absorber coefficient,
since $m^{1-c}\ge\lambda_0^{c-1}k^{1-c}$, $m^{1-c}\le k^{1-c}$ and
$m^{c^2}\ge k^{c^2}$.

\Needspace{8\baselineskip}
\begin{lemma}
\label{lem:simp:profile-marginals}
Let $s\ge1$ and $a_1,\ldots,a_s$ be positive integers, let $c:=\sum_i a_i\ge3$,
and let $J\ge1$. Let $\mathcal T$ be a fixed finite family of absorber templates
with class sizes $(a_1,\ldots,a_s)$.
Let $a>0$ and $B>1$. There are $\eta_0>0$ and $k_0>1$ such that
the following holds for every real $k\ge k_0$ with all $a_i k$ integral.
Let $V_1,\ldots,V_s$ be disjoint sets with $|V_i|=a_i k$, and let
$\mathcal C$ be a finite indexed family of $c$-cycles on $\bigcup_i V_i$,
each meeting $V_i$ in $a_i$ vertices for every $i\in[s]$.
Assume that $|\{C\in\mathcal C:V(C)=X\}|\le J$
for every $X\in\binom{\bigcup_iV_i}{c}$.
Let $0\le\eta\le\eta_0$ and let $\phi$ have cycle weight and absorber
estimates at scale $k$, with error $\eta$, coefficient bound $B$
and absorber coefficient $a$, for $\mathcal T$.
Then there is $\psi:\mathcal C\to\mathbb R_{\ge0}$ satisfying
\begin{equation*}
 \sum_{C\in\mathcal C:v\in V(C)}\psi(C)=1\quad(v\in\bigcup_iV_i),\qquad
 \frac{k^{1-c}}{2B}\le\psi(C)\le2Bk^{1-c}
       \quad(C\in\mathcal C).
\end{equation*}
\end{lemma}

\Needspace{8\baselineskip}
\begin{lemma}
\label{lem:simp:profile-factor}
Let $s\ge1$ and $a_1,\ldots,a_s$ be positive integers, let $c:=\sum_i a_i\ge3$,
and let $J\ge1$. Let $\mathcal T$ be a fixed finite family of absorber templates
with class sizes $(a_1,\ldots,a_s)$.
Let $a>0$ and $B>1$. There exist $\eta_*>0$ and an integer $k_0$
such that the following holds for every integer $k\ge k_0$.
Let $V_1,\ldots,V_s$ be disjoint sets with $|V_i|=a_i k$, and let
$\mathcal C$ be a finite indexed family of $c$-cycles on $\bigcup_i V_i$,
each meeting $V_i$ in $a_i$ vertices for every $i\in[s]$.
Assume that $|\{C\in\mathcal C:V(C)=X\}|\le J$
for every $X\in\binom{\bigcup_iV_i}{c}$.
Let $\phi$ have cycle weight and absorber estimates at scale $k$,
with error $\eta_*$, coefficient bound $B$ and absorber
coefficient $a$, for $\mathcal T$.
Then there is a factor $\mathcal F\subseteq\mathcal C$
on $\bigcup_iV_i$.
\end{lemma}

\begin{proof}[Proof of Lemma~\ref{lem:simp:profile-marginals}]
Let $h:=c^2$, and take $k_0:=2$.
For $X\in\mathcal R_{\mathbf a}$ and
$\alpha=(T,f,(C_{j,D}))\in\mathcal A_{\mathcal C}^{\mathcal T}(X)$,
write $\mathcal M_j(\alpha):=\{C_{j,D}:D\in\mathcal M_j^T\}$ for its
two indexed cycle factors. Define
\begin{equation*}
 T_X(C):=\frac{1}{|\mathcal A_{\mathcal C}^{\mathcal T}(X)|}
 \sum_{\alpha\in\mathcal A_{\mathcal C}^{\mathcal T}(X)}
 \left(\mathbf1_{\{C\in\mathcal M_1(\alpha)\}}
       -\mathbf1_{\{C\in\mathcal M_0(\alpha)\}}\right).
\end{equation*}
Each free vertex occurs once in each of $\mathcal M_0(\alpha)$ and
$\mathcal M_1(\alpha)$, whereas each root occurs only in
$\mathcal M_1(\alpha)$, so
\begin{equation}
 \sum_{C\ni v}T_X(C)=\ind_{\{v\in X\}}.
 \label{eq:repair:trade-incidence}
\end{equation}
For a fixed template and cycle position, each of the at most $2c$ maps of the
position onto a cycle $C$ disjoint from $X$ fixes $c$ free vertices, leaving
$O(k^{h-c})$ labeled absorbers. A contributing cycle meeting $X$ belongs to
$\mathcal M_1(\alpha)$ and meets $X$ once. Each map of the position onto it
fixes $c-1$ free vertices, leaving $O(k^{h-c+1})$ labeled absorbers. A cycle meeting $X$ twice
or more cannot contribute. There are only boundedly many templates,
cycle positions and members of $\mathcal C$ on each chosen vertex set.
Dividing these counts by
$|\mathcal A_{\mathcal C}^{\mathcal T}(X)|\ge ak^h$ gives
\begin{equation}
 |T_X(C)|\le K_1\bigl(k^{-c}
       +\ind_{\{V(C)\cap X\ne\varnothing\}}k^{1-c}\bigr).
 \label{eq:repair:trade-spread}
\end{equation}
Here and below, the counting constants depend only on
$s,(a_i)_{i\in[s]},J,\mathcal T,a,B$.

Write $z_v:=1-\sum_{C\ni v}\phi(C)$ and $n_i:=a_i k$. Since each
cycle uses $a_i$ vertices in class $i$, we have
$\sum_{v\in V_i}z_v=a_i\left(k-\sum_C\phi(C)\right)$. Thus the mean
$\mu:=n_i^{-1}\sum_{v\in V_i}z_v$ is independent of $i$ and satisfies
$|\mu|\le\eta$. The numbers $y_v:=z_v-\mu$ therefore sum to zero in each class.
We seek coefficients $t_X$, indexed by $X\in\mathcal R_{\mathbf a}$,
with $\sum_{X\ni v}t_X=z_v$ for every $v$, since
\eqref{eq:repair:trade-incidence} then ensures that adding
$\sum_Xt_XT_X$ to $\phi$ changes $\sum_{C\ni v}\phi(C)$ by $z_v$ at each $v$.
Let $M:=|\mathcal R_{\mathbf a}|=\prod_i\binom{n_i}{a_i}$.
We define
\begin{equation*}
t_X:=\frac1M\left(k\mu+
   \sum_{i=1}^s\frac{n_i(n_i-1)}{a_i(n_i-a_i)}
                      \sum_{v\in X\cap V_i}y_v\right).
\end{equation*}
Let $X_i$ be independent uniform $a_i$-subsets of $V_i$.
Then $X:=\bigcup_iX_i$ is uniform on $\mathcal R_{\mathbf a}$. For $v\in V_i$,
\begin{equation*}
 \Pr(v\in X_i)=\frac1k,\qquad
 \mathbb E\left[\ind_{\{v\in X_i\}}\sum_{u\in X_i}y_u\right]
   =\frac{a_i(n_i-a_i)}{n_i(n_i-1)}y_v.
\end{equation*}
The second identity follows by separating $u=v$ and using
$\sum_{u\in V_i\setminus\{v\}}y_u=-y_v$. For $\ell\ne i$, independence and $\sum_{u\in V_\ell}y_u=0$ give
$\mathbb E[\mathbf1_{\{v\in X_i\}}\sum_{u\in X_\ell}y_u]=0$.
Consequently
$\sum_{X\ni v}t_X=\mu+y_v=z_v$.
Since $k^c\le M=O(k^c)$, $|\mu|\le\eta$, $|y_v|\le2\eta$ and
$n_i(n_i-1)/(a_i(n_i-a_i))\le2k$ for $k\ge2$, we have
$|t_X|\le(4c+1)\eta k^{1-c}$.

It follows that the weighting $\psi$ defined by
$\psi(C):=\phi(C)+\sum_Xt_XT_X(C)$ satisfies $\sum_{C\ni v}\psi(C)=1$ for every $v$.
There are $O(k^c)$ root sets altogether and $O(k^{c-1})$ meeting
a fixed cycle. Equation~\eqref{eq:repair:trade-spread} therefore yields
$|\psi(C)-\phi(C)|\le K_2\eta k^{1-c}$.
Taking $\eta_0:=1/(2BK_2)$ gives both bounds on $\psi(C)$ in the statement.
\end{proof}

\begin{proof}[Proof of Lemma~\ref{lem:simp:profile-factor}]
If $\mathcal T=\varnothing$, then for $k\ge1$ the set $\mathcal R_{\mathbf a}$ is
nonempty while every $\mathcal A_{\mathcal C}^{\mathcal T}(X)$ is empty, so no
$\phi$ has cycle weight and absorber estimates for $\mathcal T$. Thus the lemma holds with any
$\eta_*>0$ and $k_0:=1$, and we may assume $\mathcal T\ne\varnothing$.
Let $h:=c^2$.
Let $\eta_{\rm cor},k_{\rm cor}$ be supplied by
Lemma~\ref{lem:simp:profile-marginals} with $a/2$ and $2^{c-1}B$ playing the
roles of $a$ and $B$.
For every $X\in\mathcal R_{\mathbf a}$ and every $v\notin X$,
at most $C_{\rm abs}k^{h-1}$ members of
$\mathcal A_{\mathcal C}^{\mathcal T}(X)$ have $v$ as a free vertex, where
$C_{\rm abs}$ depends only on $c,J,\mathcal T$.
Also, for distinct $v,w$, the bound of $J$ cycles on each vertex set and
$\phi(C)\le Bk^{1-c}$ give
$\sum_{C:v,w\in V(C)}\phi(C)\le J\binom{ck-2}{c-2}Bk^{1-c}\le C_{\rm deg}/k$,
where $C_{\rm deg}:=JBc^{c-2}$. Set $K_{\rm cd}:=2^cC_{\rm deg}$,
$L_{\rm abs}:=|\mathcal T|\,h!\,c!\,J^{2c+1}$ and
$p_0:=a/(L_{\rm abs}\prod_ia_i^{ca_i})$. We choose
\begin{equation*}
 0<1/k_0\ll\gamma\ll\rho\ll\delta\ll\eta_*
 \ll\eta_{\rm cor},a,p_0,1/C_{\rm abs},1/C_{\rm deg},1/B,1/J,1/c,
\end{equation*}
with $k_0\ge2k_{\rm cor}$.

We first construct $A_0$ with $|A_0|\le\delta k$ and
$|A_0\cap V_i|=a_iq_0$ for an integer $q_0\ge0$, such that
$A_0\cup W$ has a factor for every
$W\subseteq(\bigcup_iV_i)\setminus A_0$ satisfying
$|W|\le\gamma k$ and $|W\cap V_i|=a_iq$ for an integer $q\ge0$.
As in the proof of Lemma~1.1 of Lo and Markstr\"om~\cite{LoMarkstrom2015}, we
secure in advance, for every root set, many absorbers with pairwise disjoint
free vertex sets. Here the disjointness comes from a random partition into
blocks instead of deleting overlapping sets, and the blocks and the root sets
have prescribed class sizes.

For $X\in\mathcal R_{\mathbf a}$, we call a set $Q$ \emph{usable for $X$} if
$Q=f([h])$ for the map $f$ of some labeled absorber for $X$. Such a
set is disjoint from $X$, has $ca_i$ vertices in $V_i$ for every $i$, and has a
factor. A labeled absorber for $X$ with $f([h])=Q$ is determined by its
template $T$, by $f$ on $[h]$ and on $R_T$, which map onto $Q$ and $X$, and by
its $2c+1$ chosen cycles on prescribed vertex sets. So at least
$ak^h/L_{\rm abs}$ sets are usable for $X$.
Set $m:=\lfloor\rho k\rfloor$. Independently for each $i$, take a uniform
ordered partition of $V_i$ into $m$ parts of size $ca_i$ and one part of size
$a_i(k-cm)\ge0$, and for $j\in[m]$ let the block $Q_j$ be the union of the $j$-th parts
of all classes. Each $Q_j$ is uniform among the
$\prod_i\binom{a_ik}{ca_i}\le\prod_ia_i^{ca_i}k^h$ sets with $ca_i$ vertices in
$V_i$ for every $i$. So the number $Y_X$ of indices $j$ such that $Q_j$ is
usable for $X$ satisfies $\mathbb EY_X\ge p_0m$. An exchange in one class
changes at most two of the sets $Q_j$, and hence changes $Y_X$ by at most $2$.
The partition case of Lemma~\ref{lem:simp:product-sampling}, with one
coordinate for each class, therefore gives
$\Pr(Y_X<p_0m/2)\le\exp(-2(p_0m/2)^2/(4ck))\le\exp(-p_0^2\rho^2k/(32c))$, as
$\sum_i4|V_i|=4ck$ and $m\ge\rho k/2$. A union bound over the at most $(ck)^c$
root sets gives an outcome with $Y_X\ge p_0m/2$ for every
$X\in\mathcal R_{\mathbf a}$.

Let $A_0$ be the union of the sets $Q_j$ that are usable for at least one
$X\in\mathcal R_{\mathbf a}$, and let $q_0$ be $c$ times their number. Then
$|A_0\cap V_i|=a_iq_0$ and $|A_0|\le hm\le\delta k$.
For a set $W$ as above, the class-size identities give a partition
of $W$ into $q$ members of $\mathcal R_{\mathbf a}$. Since
$Y_X\ge p_0m/2>\gamma k\ge q$ for every root set $X$, we can assign to these
root sets, one after another, distinct sets $Q_j$, each usable for its root
set. For each assigned $Q_j$, a labeled absorber for its root set $X$ with
$f([h])=Q_j$ gives a factor on $Q_j\cup X$, and every other
$Q_j\subseteq A_0$ has a factor. Their union is a factor on $A_0\cup W$, and
for $W=\varnothing$ a factor on $A_0$.

Let $V_i':=V_i\setminus A_0$ and
$\mathcal C':=\{C\in\mathcal C:V(C)\cap A_0=\varnothing\}$.
For every $X\in\mathcal R_{\mathbf a}$ disjoint from $A_0$,
\begin{equation*}
 |\mathcal A_{\mathcal C'}^{\mathcal T}(X)|
 \ge(a-C_{\rm abs}\delta)k^h\ge(a/2)k^h.
\end{equation*}
For every $v\notin A_0$, the cycles of $\mathcal C$ through $v$ that meet
$A_0$ have total weight at most
$\sum_{x\in A_0}\sum_{C\ni v,x}\phi(C)\le|A_0|C_{\rm deg}/k\le C_{\rm deg}\delta$.
The classes $V_i'$ have sizes $a_i k'$, where $k':=k-q_0$ is
an integer and $k/2\le k'\le k$. Thus
$\phi|_{\mathcal C'}$ satisfies the cycle weight and absorber estimates at
scale $k'$ with coefficient bound $2^{c-1}B$ (by the paragraph after
Definition~\ref{def:cycle:weight-absorber-estimates} with $1/2$ playing the role of $\lambda_0$), absorber coefficient $a/2$ and error $\eta_*+C_{\rm deg}\delta\le\eta_{\rm cor}/2$.
Since $k'\ge k/2\ge k_{\rm cor}$,
Lemma~\ref{lem:simp:profile-marginals} gives a weighting $\psi$ on
$\mathcal C'$ with $\sum_{C\in\mathcal C':\,v\in V(C)}\psi(C)=1$ for every remaining vertex $v$ and
$\psi(C)\le2^cB(k')^{1-c}$.

Let $\mathcal H$ have vertex set $\bigcup_iV_i'$, indexed edge set
$\mathcal C'$ and incidence map $C\mapsto V(C)$, with weights $\psi(C)$.
For distinct $v,w\in V(\mathcal H)$,
\begin{equation*}
 d_\psi^{\mathcal H}(v,w)
 \le J\binom{ck'-2}{c-2}2^cB(k')^{1-c}
 \le K_{\rm cd}/k'.
\end{equation*}
We apply the weighted hypergraph matching lemma (Lemma~\ref{lem:new:weighted-resource-matching}) with $c$, $2$,
$K_{\rm cd}$, $1$, $\gamma/(2c)$ and $k'$ playing the roles of $r$, $B$, $C_{\rm cg}$,
$a$, $\gamma$ and $n$, with the weighting $\psi$, with $\{V(\mathcal H)\}$ playing the role of $\mathcal S$
and with no functions $g$. As $k'\ge k/2\ge c$, we have
$k'\le|V(\mathcal H)|=ck'\le(k')^2$.
Every vertex of $\mathcal H$ has weighted degree one under $\psi$.
Let $M$ be the resulting matching and $W$ its uncovered set. Then
$W$ has at most
$(\gamma/(2c))ck'\le\gamma k/2$ vertices.
Every selected cycle uses $a_i$ vertices of $V_i'$, so
$|W\cap V_i'|=a_iq$ for the nonnegative integer $q:=k'-|M|$.
The factor on $A_0\cup W$ constructed
above, together with $M$, is the required factor.
\end{proof}

\Needspace{8\baselineskip}
\section{Cycle factors with and without prescribed vertices}

For a bounded set $Z$ with $a_iz$ vertices in each class $V_i$, where $z$ is an integer with $0\le z\le q$, Theorem~\ref{thm:simp:profile-finite-cleanup} gives a disjoint bounded set $S$ such that $S$ and $S\cup Z$ have cycle
factors with disjoint auxiliary edge sets. In the proof, $S$ consists of uniform samples of $a_it$ vertices from the sets $V_i\setminus(Z\cup T_{\rm forb})$, for a bounded forbidden set $T_{\rm forb}$. The vertex sums over the
cycles whose other vertices lie in $S$, also at the vertices of $Z$, and the absorber counts
concentrate, and Lemma~\ref{lem:simp:profile-factor} at scale $t$ gives a factor
$D^0$ on $S$. Among the cycles on $S\cup Z$ meeting $Z$ at most once, those
meeting $Z$ add $O(q/t)$ at each vertex of $S$, and removing those sharing an
auxiliary edge with $D^0$ costs $O(1/t)$ at each vertex. No cycle of a counted absorber meets $Z$ twice,
since its free vertices lie in $S$ and each of its cycles contains at most one
of its roots. Few absorbers use an edge of $D^0$. So, for $t$ large after $q$, Lemma~\ref{lem:simp:profile-factor} at scale
$t+z$ gives $D^1$.

Directed cycles and cycles with prescribed edge types are allowed.
Distinct members of the indexed cycle family with the same vertex set are counted
separately in the multiplicity bound $J$.
For a cycle or factor $D$, let
\begin{equation*}
 E_{\rm aux}(D):=\{\{x,y\}:\text{$D$ has an edge or arc with endpoints $x,y$}\}.
\end{equation*}

\begin{theorem}
\label{thm:simp:profile-finite-cleanup}
Let $s\ge1$ and $a_1,\ldots,a_s$ be positive integers, let $c:=\sum_i a_i\ge3$,
and let $J\ge1$. Let $\mathcal T$ be a fixed finite family of absorber templates
with class sizes $(a_1,\ldots,a_s)$.
Let
$a>0$ and $B>1$. There exists $\eta>0$ such that, for every integer
$q\ge0$, there is an integer $t\ge1$ such that, for every
$F_0,\Delta_{\rm forb}\ge0$, there is $k_0>1$ with the following property.

Let $k\ge k_0$ be real with all $a_i k$ integral, and let
$V_1,\ldots,V_s$ be disjoint sets with $|V_i|=a_i k$. Let
$\mathcal C$ be a finite indexed family of $c$-cycles on $\bigcup_i V_i$,
each meeting $V_i$ in $a_i$ vertices for every $i\in[s]$.
Suppose $|\{C\in\mathcal C:V(C)=X\}|\le J$
for every $X\in\binom{\bigcup_iV_i}{c}$. Let
$\phi:\mathcal C\to\mathbb R_{\ge0}$, let
$T_{\rm forb}\subseteq\bigcup_iV_i$ have $|T_{\rm forb}|\le F_0$, and let $J_0$
be a simple graph on $\bigcup_iV_i$ with $\Delta(J_0)\le \Delta_{\rm forb}$.

Suppose $\phi$ has cycle weight and absorber estimates at scale $k$,
with error $\eta$, coefficient bound $B$ and absorber coefficient
$a$, for $\mathcal T$.

Let $Z\subseteq\bigcup_iV_i$ satisfy $|Z\cap V_i|=a_i z$
for every $i\in[s]$, where $z$ is an integer with $0\le z\le q$.
Then there is a set $S\subseteq(\bigcup_iV_i)\setminus(Z\cup T_{\rm forb})$,
independent in $J_0$, with $|S\cap V_i|=a_it$ for every $i\in[s]$.
There are factors $D^0,D^1\subseteq\mathcal C$ on $S$ and $S\cup Z$,
respectively, with $E_{\rm aux}(D^0)\cap E_{\rm aux}(D^1)=\varnothing$.
Each cycle of $D^1$ contains at most one vertex of $Z$.
\end{theorem}
\begin{proof}
Let $h:=c^2$, $a_{\rm fac}:=a/2^{h+3}$ and $B_{\rm fac}:=2^{c-1}B$.
Let $\eta_{\rm fac}>0$ and $k_{\rm fac}$ be supplied by
Lemma~\ref{lem:simp:profile-factor} with $a_{\rm fac}$ and $B_{\rm fac}$ playing
the roles of $a$ and $B$, and set $\eta:=\eta_{\rm fac}/4$ and
$\xi:=\eta_{\rm fac}/4$. Unless subscripts show further dependencies, the counting
constants below depend only on $s,(a_i)_{i\in[s]},J,\mathcal T,a,B$. Given $q$, let $t\ge\max\{q,k_{\rm fac}\}$
be an integer that is sufficiently large in terms of $q$ and these parameters.
Given $F_0$ and $\Delta_{\rm forb}$, let $k_0$ be sufficiently large in terms of
$t$, $q$, $F_0$, $\Delta_{\rm forb}$ and these parameters.

\emph{The sample $S$.}
Independently for each $i$, let $(v_{i,1},\ldots,v_{i,a_it})$ be a uniformly
chosen ordered tuple of distinct vertices of $V_i\setminus(Z\cup T_{\rm forb})$.
Let $S_i:=\{v_{i,1},\ldots,v_{i,a_it}\}$ and $S:=\bigcup_iS_i$.
For $\phi_t:=(k/t)^{c-1}\phi$ and $v\in S\cup Z$, write
\begin{equation*}
 \Phi(v):=\sum_{\substack{C\in\mathcal C:\ v\in V(C)\\
                         V(C)\setminus\{v\}\subseteq S}}\phi_t(C).
\end{equation*}
For $v\in Z$ the samples stay unconditioned. For $v\in V_i\setminus(Z\cup T_{\rm forb})$
and a sample position $(i,j)$, we condition on $v_{i,j}=v$. Then the other
vertices sampled in class $i$ form a uniform $(a_it-1)$-subset of
$V_i\setminus(Z\cup T_{\rm forb}\cup\{v\})$, and the other classes are unaffected.
Since $|Z\cup T_{\rm forb}|\le cq+F_0$, $\phi\le Bk^{1-c}$ and two prescribed vertices lie
in $O(k^{c-2})$ cycles, the cycles through $v$ and another vertex of $Z\cup T_{\rm forb}$
have total original weight $O((q+F_0)/k)$. Each remaining cycle has its other
$c-1$ vertices in $S$ with probability $(t/k)^{c-1}(1+O(1/t)+O_{q,F_0}(1/k))$,
the product of the falling-factorial ratios of the classes. Thus the expected
value of $\Phi(v)$ is
\begin{equation}
 1\pm\bigl(\eta+O(1/t)+O_{q,F_0}(1/k)\bigr).
 \label{eq:new:finite-weighted-cleanup:F12}
\end{equation}
An exchange in one sampled set, with $v$ fixed,
affects $O(t^{c-2})$ cycles through $v$, each of weight at most $Bt^{1-c}$, and
so changes $\Phi(v)$ by at most $K_1/t$. As $\Phi(v)$ depends only on the
sampled sets, the subset case of Lemma~\ref{lem:simp:product-sampling}, applied to the remaining sets of
total size at most $ct$, bounds the probability of a deviation larger than
$\xi$ by $2\exp(-2\xi^2t/(cK_1^2))$.

For $X\in\mathcal R_{\mathbf a}$ contained in $S\cup Z$, let
$A_X(S)$ count the members of $\mathcal A_{\mathcal C}^{\mathcal T}(X)$
whose free vertices all lie in $S$. For the vertices of $X$ outside $Z$, we fix
positions in the ordered samples and condition on these positions carrying
these vertices. In class $i$ the remaining sampled vertices then form a uniform
$(a_it-|X\cap S_i|)$-subset of $V_i\setminus(Z\cup T_{\rm forb}\cup X)$, independently
across classes. At least $ak^h-O((q+F_0)k^{h-1})$ members of
$\mathcal A_{\mathcal C}^{\mathcal T}(X)$ have all free vertices outside
$Z\cup T_{\rm forb}$. Each has $ca_i$ free vertices in class $i$, so its
inclusion probability is
\begin{equation*}
 \prod_i\frac{(a_it-|X\cap S_i|)_{ca_i}}
                  {(a_ik-|(Z\cup T_{\rm forb})\cap V_i|-|X\cap S_i|)_{ca_i}}
 =(t/k)^h\bigl(1+O(1/t)+O_{q,F_0}(1/k)\bigr),
\end{equation*}
where $(x)_j:=x(x-1)\cdots(x-j+1)$. Thus the conditional expectation
of $A_X(S)$ is at least $at^h/2$. An exchange changes $A_X(S)$ by at most
$K_2t^{h-1}$, since each affected labeled absorber contains an exchanged free
vertex. So Lemma~\ref{lem:simp:product-sampling} bounds the probability that $A_X(S)<at^h/4$ by
$2\exp(-\kappa_0t)$, where $\kappa_0:=a^2/(8cK_2^2)$.
Averaging these uniform conditional bounds and taking a union bound over
the $ct+|Z|$ sample positions and vertices of $Z$, and over the at most $\binom{ct+|Z|}{c}$ choices of $c$ of them carrying $X$, gives
failure probability less than $1/4$.
Also $\mathbb E e(J_0[S])=O(\Delta_{\rm forb}t^2/k)<1/4$ for large $k$.
So, by \eqref{eq:new:finite-weighted-cleanup:F12} and Markov's inequality,
we may fix an outcome with $E(J_0[S])=\varnothing$ such that
\begin{equation*}
 \Phi(v)=1\pm (\eta+\xi+O(1/t)+O_{q,F_0}(1/k))
       \quad(v\in S\cup Z),\qquad
 A_X(S)\ge at^h/4
       \quad(X\in\mathcal R_{\mathbf a},\ X\subseteq S\cup Z).
\end{equation*}

\emph{The factor $D^0$ on $S$.}
Let $\mathcal C^0:=\{C\in\mathcal C:V(C)\subseteq S\}$. The weights of
$\phi_t|_{\mathcal C^0}$ lie in $[B^{-1}t^{1-c},Bt^{1-c}]$, their sum at each
$v\in S$ is $\Phi(v)=1\pm\eta_{\rm fac}$ for large $t,k$, and each
$X\in\mathcal R_{\mathbf a}$ contained in $S$ has at least $at^h/4$ absorbers
in $\mathcal C^0$. Lemma~\ref{lem:simp:profile-factor}, with $t$, $a_{\rm fac}$ and $B_{\rm fac}$
playing the roles of $k$, $a$ and $B$, gives a factor $D^0$ on $S$.

\emph{The factor $D^1$ on $S\cup Z$.}
Let $\mathcal C^1$ consist of the cycles in $\mathcal C$ on $S\cup Z$
that meet $Z$ at most once and satisfy
$E_{\rm aux}(C)\cap E_{\rm aux}(D^0)=\varnothing$.
For $v\in S$, the cycles through $v$ that meet $Z$ exactly once
have total weight at most $K_3q/t$: prescribing their vertex in $Z$
leaves $O((t+q)^{c-2})$ cycles, each of weight at most $Bt^{1-c}$.
For $v\in Z$, these cycles are already counted by $\Phi(v)$.
The cycles through any $v\in S\cup Z$ that meet $Z$ at most once and share an
auxiliary edge with $D^0$ have total weight at most $K_4/t$. Indeed, at most
two edges of $D^0$ meet $v$ and fix one further vertex each, the at most $ct$
other edges fix two each, and each vertex set carries at most $J$ cycles.

Fix $X\in\mathcal R_{\mathbf a}$ with $X\subseteq S\cup Z$. The free vertices
of a counted absorber lie in $S$, and each of its cycles meets $X$ at most once.
So its cycles meet $Z$ at most once and use no edge of $D^0$ with both ends in
$X$. Using one of the at most $2c$ edges of $D^0$ with exactly one end in $X$
fixes one free vertex, and using one of the $O(t)$ edges disjoint from $X$
fixes two. Thus at most $K_5t^{h-1}\le at^h/8$ absorbers are lost, which leaves
at least $at^h/8$ in $\mathcal C^1$ for each root set.
At scale $t+z\in[t,2t]$, we use the following bounds on the cycle weights
$\phi_t(C)$ and on the lower bound $at^h/8$ for the surviving absorbers of each
root set.
\begin{equation*}
 B^{-1}(t+z)^{1-c}\le\phi_t(C)\le B_{\rm fac}(t+z)^{1-c},\qquad
 at^h/8\ge a_{\rm fac}(t+z)^h.
\end{equation*}
For some fixed $K_6$ and every $v\in S\cup Z$, the total $\phi_t$-weight of the
cycles in $\mathcal C^1$ through $v$ differs from one by at most
$\eta+\xi+K_6(q+1)/t+O_{q,F_0}(1/k)\le\eta_{\rm fac}$.
Lemma~\ref{lem:simp:profile-factor}, with $t+z$, $a_{\rm fac}$ and $B_{\rm fac}$
playing the roles of $k$, $a$ and $B$, gives $D^1\subseteq\mathcal C^1$, as
required.
\end{proof}

\Needspace{8\baselineskip}
\section{Cycle factors after independent vertex sampling}

With high probability, Lemma~\ref{lem:new:bernoulli-factor} finds cycle
factors on all sets $U''$ that are close to a random vertex sample $U'$ and satisfy the necessary conditions on their sizes, avoiding the physical edges of any given graph $F$ of small maximum degree, as the cover-down steps require
(Section~\ref{sec:overview:completion}). Estimating the vertex sums
\eqref{eq:fresh:sampled-root-load} and the absorber counts at every vertex and
root set of $U$, sampled or not, makes the passage to $U''$ and the deletion of
$F$ deterministic.
In case~\textup{(ii)}, distinct paired absorbers for the same root set give
distinct labeled absorbers, which gives
\eqref{eq:paired-absorbers:template-bound}, so
Lemma~\ref{lem:simp:profile-factor} applies in both cases.

\Needspace{8\baselineskip}
In the following lemma, the cycle family $\mathcal C$, the weighting $\phi$,
the counted absorbers, and all directions and assigned edge types
are fixed before sampling. Its scale $k$ is the size of the vertex set $U$ in
case~\textup{(i)} and of the class $A$ in case~\textup{(ii)}, whereas the
scale in Lemma~\ref{lem:simp:profile-factor} is the number of cycles in the
factor. The proof passes to the latter scale before applying that lemma.
In the typed case, let $\pi$ be a fixed permutation of a
finite ambient set containing the auxiliary endpoints of the arcs of all cycles in
$\mathcal C$, with physical images given
by \eqref{eq:physical:image-map}. Then $V(C)$ denotes the set of auxiliary
endpoints of the arcs of $C$, and the sampled subsets need not be $\pi$-invariant.

\paragraph{Paired absorbers for two vertex classes.}
Paired absorbers, defined below, are used in case~\textup{(ii)} of the following lemma
and in Sections~\ref{sec:new:hub-factors},
\ref{sec:local:wheel-factors-extensions} and~\ref{sec:four:marked-absorber}.
Fix an integer $c\ge3$ and write $r:=c-1$. Let $\mathcal C$ be a finite indexed family of directed or undirected $c$-cycles with any prescribed edge types, each with one vertex in $A$ and $r$ in $B_1$, where the two classes are disjoint. The prescribed root sets form the family
\begin{equation}
 \mathcal R_r(A,B_1):=\{X\subseteq A\cup B_1:|X\cap A|=1,\ |X\cap B_1|=r\}.
 \label{eq:roots:two-classes}
\end{equation}
For $X\in\mathcal R_r(A,B_1)$, let $\mathcal A_{\mathcal C}(X)$ be the family of \emph{paired absorbers}\phantomsection\label{gls:paired-cycle-factor-absorbers:two-class} defined as follows. Consider a tuple $\alpha$ consisting of an ordering $(x_0,\ldots,x_r)$ of $X$, an ordered tuple $(y_0,\ldots,y_r)$, an ordered tuple $(p_{i,1},\ldots,p_{i,r})$ for each $0\le i\le r$, and chosen members $C_*,C_i^0,C_i^1$ of $\mathcal C$. The free vertices $y_i,p_{i,j}$ are pairwise distinct and outside $X$. We require $x_0,y_0\in A$ and $x_i,y_i\in B_1$ for $1\le i\le r$. Write $P_i:=\{p_{i,1},\ldots,p_{i,r}\}$. Among these tuples, $\mathcal A_{\mathcal C}(X)$ consists of those satisfying
\begin{equation}
 V(C_*)=\{y_0,\ldots,y_r\},\qquad V(C_i^0)=P_i\cup\{y_i\},\qquad V(C_i^1)=P_i\cup\{x_i\}
 \quad(0\le i\le r).
 \label{eq:paired-absorbers:two-classes}
\end{equation}
We count every permitted ordering and choice of members of $\mathcal C$. The orderings specify tuple positions and need not follow the cycles. The free set $S:=V(C_*)\mathbin{\dot\cup}\mathop{\dot\bigcup}_{i=0}^r P_i$ has $c$ vertices in $A$ and $rc$ in $B_1$. The cycles $C_i^0$ form a factor on $S$, and $C_*$ together with the cycles $C_i^1$ forms a factor on $S\cup X$.

For\phantomsection\label{gls:all-absorber-templates} class sizes $\mathbf a=(a_1,\ldots,a_s)$, let $\mathcal T^{\rm all}_{\mathbf a}$ be the
family of all absorber templates (Definition~\ref{gls:cycle-factor-absorber-templates}) with class sizes $\mathbf a$ and with edge
types, if any, in $\{0,K\}$. It is finite and depends only on $\mathbf a$.

\begin{lemma}
\label{lem:new:bernoulli-factor}
Let $a,J>0$ and $B>1$, and let $c\ge3$ be an integer.
There are $\eta_0,\zeta>0$ such that, for every $\rho\in(0,1)$,
there is $k_0$
for which the following holds for $k\ge k_0$.
Let $\mathcal C$ be a finite indexed family of $c$-cycles on $U$, with
$|\{C\in\mathcal C:V(C)=X\}|\le J$ for every $X\in\binom Uc$.
Consider either of the following choices of vertex classes and absorbers.
\begin{enumerate}[label=\textup{(\roman*)}]
\item $|U|=k$, and $\mathcal T$ is a fixed finite family of one-class
absorber templates with class size $c$. For $X\in\binom Uc$, we count
the labeled absorbers in $\mathcal A_{\mathcal C}^{\mathcal T}(X)$.
\item $U=A\mathbin{\dot\cup} B_1$, $|A|=k$,
$(c-1)k/2\le|B_1|\le2(c-1)k$, and each cycle meets $A$ once.
For each $X\in\mathcal R_{c-1}(A,B_1)$, the absorber family is
$\mathcal A_{\mathcal C}(X)$ in \eqref{eq:paired-absorbers:two-classes},
with $r=c-1$ and classes $A,B_1$.
\end{enumerate}
Suppose $\phi:\mathcal C\to\mathbb R_{\ge0}$ satisfies the three
inequalities in Definition~\ref{def:cycle:weight-absorber-estimates} at
scale $k$, with error $\eta_0$, coefficient bound $B$ and absorber
coefficient $a$, counting the absorbers specified in the chosen case.
Let $V_{\rm phys}$ consist of the vertices of $U$ used by the cycles in
$\mathcal C$ or by the absorbers counted over all root sets $X$,
together, in the typed case, with $\pi(y)$ for every type-$K$ arc $x\to y$ in
these cycles or in the cycles of these absorbers.
Form $U'\subseteq U$ by including each vertex independently with probability $\rho$.
With probability at least $1-k^{-10}$, for every $U''\subseteq U$ with
$|U''\triangle U'|\le\zeta\rho k$ and every graph $F$ on $V_{\rm phys}$
with $\Delta(F)\le\zeta\rho k$, there is a family $\mathcal P\subseteq\mathcal C$
such that the vertex sets $V(C)$, $C\in\mathcal P$, partition $U''$ and
$E_{\rm phys}(C)\cap E(F)=\varnothing$ for each $C\in\mathcal P$, provided
$c\mid|U''|$ in \textup{(i)}, or
$|U''\cap B_1|=(c-1)|U''\cap A|$ in \textup{(ii)}.
\end{lemma}

\begin{proof}
Set $h:=c^2$. In case \textup{(ii)}, each tuple in $\mathcal A_{\mathcal C}(X)$
determines a labeled absorber as follows. Let
\[
 f(h+i+1)=x_i,\qquad f(i+1)=y_i,\qquad
 f(c+i(c-1)+j)=p_{i,j}
 \quad(0\le i<c,\ 1\le j<c).
\]
Give each position in $[h+c]$ the class of its image under $f$.
Relabeling each $C_i^0$ by $f^{-1}$ gives the cycles of a factor
$\mathcal M_0^T$ on $[h]$, and relabeling $C_*$ and each $C_i^1$ gives a factor
$\mathcal M_1^T$ on $[h+c]$, with all prescribed directions and types. These
factors and the class map form a template $T$. Let $\mathcal T$ consist of the
templates so obtained for all $X\in\mathcal R_{c-1}(A,B_1)$. The map $f$ and the chosen members of
$\mathcal C$ recover the tuple, so
\begin{equation}
 |\mathcal A_{\mathcal C}(X)|\le|\mathcal A_{\mathcal C}^{\mathcal T}(X)|
 \qquad(X\in\mathcal R_{c-1}(A,B_1)).
 \label{eq:paired-absorbers:template-bound}
\end{equation}
The same injection applies after restricting the cycle family.
Enlarging the template family can only add labeled absorbers. So
\eqref{eq:paired-absorbers:template-bound} also holds for
$\mathcal T^{\rm all}_{(1,c-1)}$, and in case \textup{(i)} the absorber
estimate holds for $\mathcal T^{\rm all}_{(c)}$.

For each $\mathbf a\in\{(c),(1,c-1)\}$, let $\eta_*$ be given by
Lemma~\ref{lem:simp:profile-factor} for the class sizes $\mathbf a$, with
$\max\{1,J\}$, $\mathcal T^{\rm all}_{\mathbf a}$, $a/2^{h+2}$ and $(2c)^{c-1}B$
playing the roles of $J$, $\mathcal T$, $a$ and $B$, and let
$\eta_{\rm fac}>0$ be the smaller of the two values.
For any fixed map $f$ there are at most $K_cJ^{2c+1}$ labeled absorbers,
since the two factor partitions and the chosen cycles determine the template.
Let $C_{\rm loss}=C_{\rm loss}(c,B,J)$ be twice the largest constant in the
bounds $O(\zeta)$ and $O(\zeta s^h)$ on changes below, and set
$\eta_0:=\eta_{\rm fac}/4$, $\xi:=\eta_{\rm fac}/4$ and
$\zeta:=\min\{1/4,\eta_{\rm fac}/(4C_{\rm loss}),a/(4C_{\rm loss})\}$.
Given $\rho$, let $k_0$ be sufficiently large in terms of $\rho$, $a$, $J$, $B$
and $c$.

Set $s:=\rho k$. For each $v\in U$, sampled or not, define
\begin{equation}
 M_v:=\rho^{1-c}\sum_{C\ni v}\phi(C)
       \mathbf1_{\{V(C)\setminus\{v\}\subseteq U'\}}.
 \label{eq:fresh:sampled-root-load}
\end{equation}
The $c-1$ other vertices of a cycle are retained independently, so
$\mathbb EM_v=\sum_{C\ni v}\phi(C)=1\pm\eta_0$. Each vertex $y\ne v$ lies in
$O_{c,J}(k^{c-2})$ cycles through $v$, and $\phi\le Bk^{1-c}$. So changing the
indicator $\ind_{\{y\in U'\}}$ changes $M_v$ by at most $K_1/k$, where $K_1$
may depend on $\rho$. As there are at most $2ck$ indicators,
McDiarmid's bounded-differences inequality
(Theorem~\ref{thm:prelim:bounded-differences}) gives, for some $\kappa_1>0$
not depending on $k$,
\begin{equation*}
 \Pr(|M_v-\mathbb EM_v|>\xi)\le2e^{-\kappa_1k}.
\end{equation*}

For each $X\in\binom Uc$ in (i), or $X\in\mathcal R_{c-1}(A,B_1)$ in (ii),
whether or not $X\subseteq U'$, let $A_X(U')$ count the absorbers of the chosen case for $X$ whose $h$ free vertices
lie in $U'$. Its expectation is at least $ak^h\rho^h=as^h$, and changing one
indicator changes it by at most $K_2k^{h-1}$. So
Theorem~\ref{thm:prelim:bounded-differences} gives
$\Pr(A_X(U')<as^h/2)\le2e^{-\kappa_2k}$ for some $\kappa_2>0$ not depending on $k$.
For $W:=U$ in (i) and $W\in\{A,B_1\}$ in (ii),
Chernoff's inequality (Lemma~\ref{lem:prelim:chernoff}), with $k^{7/8}/(\rho|W|)$ playing the role of $\varepsilon$
(which is at most $1$ for large $k$), gives
$|U'\cap W|=\rho|W|\pm k^{7/8}$ with failure probability at most
$2\exp(-k^{3/4}/(6c\rho))$. A union bound over these sets, the $O(k)$ vertices
and the $O(k^c)$ root sets gives an event $\mathcal E$ with
$\Pr(\mathcal E^c)\le k^{-10}$ for large $k$, on which all these estimates hold.

Fix an outcome in $\mathcal E$ and any permitted $U'',F$. Let
\begin{equation*}
 \mathcal C'':=\{C\in\mathcal C:V(C)\subseteq U'',\
                         E_{\rm phys}(C)\cap E(F)=\varnothing\},
 \qquad \phi'':=\rho^{1-c}\phi|_{\mathcal C''}.
\end{equation*}
Every weight $\phi''(C)$ lies in $[B^{-1}s^{1-c},Bs^{1-c}]$.
The union $U'\cup U''$ has at most $4cs$ vertices, and a fixed pair of its
vertices lies in $O_{c,J}(s^{c-2})$ cycles on it, of total rescaled weight
$O_{c,B,J}(1/s)$. Since $|U''\triangle U'|\le\zeta s$, replacing $U'$ by $U''$
changes the sum in \eqref{eq:fresh:sampled-root-load} at each $v\in U''$ by
$O_{c,B,J}(\zeta)$.
An absorber lost in this replacement has a free vertex in $U'\setminus U''$ and
its other $h-1$ free vertices in $U'$, so the loss for each root set is
$O_{c,J}(\zeta s^h)$.

An absorber in $U''$ is lost to the deletion of $F$ exactly when one of its
cycles $C$ has $E_{\rm phys}(C)\cap E(F)\ne\varnothing$. Let $f$ be the
map of the absorber, in case \textup{(ii)} the one defined above. Then $C$ has
an edge or arc with physical image in $E(F)$, and one endpoint of this edge
or arc is $f(w)$ with $w\in[h]$, as $C$ contains at most one root
(Definition~\ref{gls:cycle-factor-absorber-templates}
and~\eqref{eq:paired-absorbers:two-classes}). If $x$ is the other endpoint,
this image is $\{x,f(w)\}$ or, in the typed case,
$\{\pi(x),f(w)\}$ or $\{x,\pi(f(w))\}$, by
\eqref{eq:physical:image-map}. As $\pi$ is injective, $x$ leaves at most
$3\Delta(F)\le3\zeta s$ choices for $f(w)$. For a root set $X\subseteq U''$
of the required class sizes, we choose $w$, the position of $x$ and the images
of the other $h+c-1$ positions, with $O_c(s^{h-1})$ choices as $|U''|\le4cs$,
then $f(w)$, and then one of the at most $K_cJ^{2c+1}$ absorbers with this
map. So the loss for $X$ is $O_{c,J}(\zeta s^h)$. Similarly, a member
$C\in\mathcal C$ with $v\in V(C)\subseteq U''$ that is lost to the deletion of $F$
has such an edge or arc with an endpoint $y\ne v$. We choose $y$ after the other
$c-1$ vertices of the cycle ($O_c(s^{c-2})$ choices, as $v$ is fixed), with at
most $3\Delta(F)\le3\zeta s$ choices for $y$ as above, and then one of the at
most $J$ members of $\mathcal C$ on these vertices. Each of them has rescaled
weight $\rho^{1-c}\phi(C)\le Bs^{1-c}$, so the loss in the sum at $v$ is
$O_{c,B,J}(\zeta)$.

For every $v\in U''$, the $\phi''$-weights through $v$ therefore sum to
$M_v\pm C_{\rm loss}\zeta$. For each root set $X\subseteq U''$ of the required
class sizes, at least $A_X(U')-C_{\rm loss}\zeta s^h$ of the absorbers counted
by $A_X(U')$ survive in $\mathcal C''$. As
$\eta_0+\xi+C_{\rm loss}\zeta\le\eta_{\rm fac}$ and $C_{\rm loss}\zeta\le a/4$,
these sums are $1\pm\eta_{\rm fac}$, and each such $X$ has at least $as^h/4$
absorbers in $\mathcal C''$.
Let $m:=|U''|/c$ in (i) and $m:=|U''\cap A|$ in (ii), the number of cycles in
the desired factor. On $\mathcal E$, as $\zeta\le1/4$ and $k$ is large,
$|U''|$ in (i) and $|U''\cap A|$ in (ii) lie between $s/2$ and $2s$. Hence
$s/(2c)\le m\le2s$, and in (ii) the other class has exactly $(c-1)m$ vertices.
So, for every $C\in\mathcal C''$,
\begin{equation*}
 \frac{m^{1-c}}{(2c)^{c-1}B}\le\frac{s^{1-c}}B\le\phi''(C)\le Bs^{1-c}
 \le(2c)^{c-1}Bm^{1-c},\qquad
 \frac{as^h}4\ge\frac a{2^{h+2}}m^h.
\end{equation*}
Thus $\phi''$ has cycle weight and absorber estimates at scale $m$, with error
$\eta_{\rm fac}$, coefficient bound $(2c)^{c-1}B$ and absorber coefficient
$a/2^{h+2}$, for $\mathcal T^{\rm all}_{(c)}$ with the single class $U''$ in
(i), and for $\mathcal T^{\rm all}_{(1,c-1)}$ with the classes $U''\cap A$ and
$U''\cap B_1$ in (ii), by \eqref{eq:paired-absorbers:template-bound}. In (i),
$m$ is an integer by the divisibility assumption. As $m\ge\rho k/(2c)$,
Lemma~\ref{lem:simp:profile-factor} applies at scale $m$ and gives the required
factor for every permitted $U'',F$ on $\mathcal E$.
\end{proof}

\section{Bounded ordinary wheel absorbers}
\label{sec:new:ordinary-relative-absorber}

The transformer method for graph decompositions was introduced in~\cite[Section~8]{BKLO2016} and developed further in~\cite[Section~6]{BKLOT2017} and~\cite[Sections~9--10]{GlockThreshold2019}.
For ordinary wheels, we use the form of the edge expansions and attachments of~\cite[Section~8]{BKLO2016} and~\cite[Section~6]{BKLOT2017} given in the third author's thesis~\cite[Section~2.8]{Oviedo2024Thesis}.
The other constructions below also follow the thesis, with new choices for $r=3$ and $r=4$ and with the cycle factors at hubs supplied by Theorem~\ref{thm:simp:profile-finite-cleanup}. For its absorbers,
the thesis assumes much stronger conditions, such as a rim graph of minimum degree at least
$(1/2+\alpha)n$, a spoke graph in which each vertex is adjacent to at least
a $(1-\varepsilon)$-proportion of the opposite part, and large $r$, with
$0<\varepsilon\ll1/r\ll\alpha$. In
Theorem~\ref{thm:new:ordinary-relative-absorber}, hypothesis
\ref{item:ordinary-relative-absorber:row} supplies new rim vertices,
\ref{item:ordinary-relative-absorber:hub} supplies new hubs, and
\ref{item:ordinary-relative-absorber:common} supplies the cycle factors
(Claim~\ref{clm:ordinary:two-factors}). The bounds $k_3=4$ and $k_4=3$ on $|S|$ in~\ref{item:ordinary-relative-absorber:row} are needed only for the choices specific to $r=3$ and $r=4$. The bound $M$ is
chosen before $f$, so that Section~\ref{sec:completion:proof} can
reserve absorbers for all terminal remainders one after another.

For extended graphs $L=(V_L,U_L,R_L,H_L)$ and
$L'=(V_{L'},U_{L'},R_{L'},H_{L'})$, their vertex parts are
\emph{compatible} if $V_L\cap U_{L'}=U_L\cap V_{L'}=\varnothing$. Their union then has vertex parts $V_L\cup V_{L'}$, $U_L\cup U_{L'}$,
rim graph $R_L\cup R_{L'}$ and spoke graph $H_L\cup H_{L'}$.
Compatibility does not require their edge sets to be disjoint.

A\phantomsection\label{gls:part-preserving-edge-bijective-homomorphism} \emph{part-preserving homomorphism} $\psi:L\to L'$ maps
$V_L$ into $V_{L'}$ and $U_L$ into $U_{L'}$, and maps rim edges to rim edges
and spokes to spokes.
For directed or typed extended graphs, this map acts on auxiliary
vertices and preserves all specified directions and types.
It is \emph{edge-bijective} if its induced map
$E(L)\to E(L')$ is a bijection of edge occurrences.
Such a map may identify nonadjacent vertices.
An injective part-preserving homomorphism is an embedding.

Let $r\ge3$. An\phantomsection\label{gls:ordinary-wheel-absorbers:formal} \emph{$r$-wheel absorber} for an extended graph $L$
is an extended graph $A$, edge-disjoint from $L$ and with compatible
vertex parts, such that $A$ and $A\cup L$ have $r$-wheel decompositions
and $A$ has no edge with both endpoints in $V(L)$.
An\phantomsection\label{gls:ordinary-wheel-transformers:formal} \emph{$r$-wheel transformer}
for vertex-disjoint extended graphs $L_1,L_2$ is an extended graph
$T$, edge-disjoint from both and with compatible parts, such that
$T\cup L_1$ and $T\cup L_2$ have $r$-wheel decompositions.

\begin{definition}[Common ordinary cycle weights and absorber counts]\label{gls:common-ordinary-cycle-weights-and-absorber-counts}
Let $r\ge3$, $d\ge2$ be integers and $\eta\ge0$, $\beta,a_*>0$, $B_{\omega}>1$.
Let $R$ be a graph on $V$, $|V|=n$, let $H$ be bipartite on
disjoint sets $V,U$, and let $\pi$ be a permutation of $V$.
The pair $(R,H)$ has \emph{common ordinary cycle weights and absorber counts} relative to $\pi$ with parameters
$(r,d,\eta,\beta,a_*,B_{\omega})$ if the following holds.
For all distinct $u,u'\in U$, let $\mathcal C_{u,u'}$ be the family of
$(3d,\pi)$-separated $r$-cycles in $R[N_H(\{u,u'\})]$, where $N_H(\{u,u'\})=N_H(u)\cap N_H(u')$.
There is a function
$\phi_{u,u'}:\mathcal C_{u,u'}\to\mathbb R_{\ge0}$ such that
\begin{equation*}
 |N_H(\{u,u'\})|\ge\beta n,
\qquad
 B_{\omega}^{-1}n^{1-r}\le\phi_{u,u'}(C)\le B_{\omega}n^{1-r}
 \quad(C\in\mathcal C_{u,u'}),
\end{equation*}
\begin{equation*}
 \sum_{\substack{C\in\mathcal C_{u,u'}\\v\in V(C)}} \phi_{u,u'}(C)=1\pm \eta
 \quad(v\in N_H(\{u,u'\})),
\end{equation*}
and the common cycle family also satisfies
\begin{equation*}
 |\mathcal A_{\mathcal C_{u,u'}}^{\mathfrak T_r}(X)|
      \ge a_*n^{r^2}\qquad(X\in\tbinom{N_H(\{u,u'\})}r).
\end{equation*}
Here\phantomsection\label{gls:one-class-templates} $\mathfrak T_r$ consists of all one-class absorber templates for
untyped undirected $r$-cycles. The last inequality counts the labeled
absorbers for $X$ with templates in $\mathfrak T_r$ and cycles in
$\mathcal C_{u,u'}$.
\end{definition}

\begin{theorem}[Bounded ordinary wheel absorbers]
\label{thm:new:ordinary-relative-absorber}
Let $r\ge3$ be an integer and let
$\beta,a_*>0$ and $B_{\omega}>1$.
There exist $\eta,\epsilon_{\rm abs}>0$ such that, for every integer $d\ge2$
and every integer $m_0\ge0$, there is $M\in\mathbb N$ with the following
property.  For every integer $f\ge0$ there is $n_0\in\mathbb N$ such
that the following holds for $n\ge n_0$.

Let $V,U$ be disjoint sets, let $|V|=n$, let $\pi$ be a permutation of $V$, let
$R$ be a graph on $V$ with
$E(R)\subseteq\{xy\in\binom V2:\operatorname{dist}_\pi(x,y)>3d\}$,
and let $H$ be a bipartite graph on $V,U$.
Let $k_3:=4$, $k_4:=3$ and $k_r:=2$ for $r\ge5$.
Assume the following.
\begin{enumerate}[label=\textup{(\roman*)}]
\item\label{item:ordinary-relative-absorber:row}
For every $S\subseteq V$ and $J\subseteq U$ with
$|S|\le k_r$ and $|J|\le2$, $|N_R(S)\cap N_H(J)|\ge\beta n$. \item\label{item:ordinary-relative-absorber:hub}
For every nonempty $(3d,\pi)$-separated set $T\subseteq V$ with
$|T|\le r+6$, $|N_H(T)|\ge\beta n$. \item\label{item:ordinary-relative-absorber:common}
The pair $(R,H)$ has common ordinary cycle weights and absorber counts relative to $\pi$ with parameters
$(r,d,\eta,\beta,a_*,B_{\omega})$.
\end{enumerate}

Let $L\subseteq(R,H)$ be $r$-wheel-divisible, with
$|V(L)|\le m_0$.  Let $I_V\subseteq V$ and $I_U\subseteq U$ satisfy
$|I_V|,|I_U|\le\epsilon_{\rm abs}n$.  Let
$I_0\subseteq V\mathbin{\dot\cup} U$ and
$F_0\subseteq\binom{V\cup U}{2}$ satisfy
$|I_0|+|F_0|\le f$.
Then there is $A_L\subseteq(R,H)$ such that, with
$N_L:=V(A_L)\setminus V(L)$,
\begin{equation*}
 |N_L|\le M,\qquad
 N_L\cap(I_V\cup I_U\cup I_0)=\varnothing,
\end{equation*}
\begin{equation*}
 E(A_L)\cap(E(L)\cup F_0)=\varnothing,\qquad
 E(A_L[V(L)])=\varnothing.
\end{equation*}
Both $A_L$ and $A_L\cup L$ have ordinary $r$-wheel decompositions.
\end{theorem}

\begin{proof}
\startlocalclaims
We construct the absorber by combining four transformers along a chain that starts at a graph obtained by adjoining wheels to $L$ and ends at a union of wheels.
Recall that $F_{\pi,\le3d}$ joins distinct vertices at $\pi$-distance at most $3d$, so
$\Delta(F_{\pi,\le3d})\le6d$. For distinct $u,u'\in U$, fix the cycle weighting
$\phi_{u,u'}$ on $\mathcal C_{u,u'}$ given by
\ref{item:ordinary-relative-absorber:common}.

\paragraph{Constants and size bounds.}
Hypothesis~\ref{item:ordinary-relative-absorber:row} with both sets empty reads
$n\ge\beta n$, which fails for every $n\ge1$ if $\beta>1$. So we may assume
$\beta\le1$. Set $J_r:=(r-1)!/2$, the number of $r$-cycles on
a fixed $r$-set, $B_{\rm cl}:=B_{\omega}(2r/\beta)^{r-1}$,
$K_1:=J_rB_{\omega}$ and $K_2:=r^2\cdot r!\cdot|\mathfrak T_r|$. Let
$\eta_{\rm cl}$ be the constant $\eta$ of
Theorem~\ref{thm:simp:profile-finite-cleanup} with $1$, $r$, $J_r$,
$\mathfrak T_r$, $a_*/2$ and $B_{\rm cl}$ playing the roles of $s$, $a_1$, $J$,
$\mathcal T$, $a$ and $B$.
A fixed pair of vertices lies in at most $J_rn^{r-2}$ cycles of
$\mathcal C_{u,u'}$, each of weight at most $B_{\omega}n^{1-r}$, so deleting a
set $D$ of vertices removes at most $K_1|D|/n$ from the weight sum at any other
vertex. A labeled absorber for a root set $X_0\subseteq N_H(\{u,u'\})\setminus D$ of
size $r$ is determined by its template, the bijection from $R_T$ onto $X_0$
given by its map and the images of the $r^2$ elements of $[r^2]$, as $\mathcal C_{u,u'}$
consists of cycles of the simple graph $R$. So at most
$K_2|D|n^{r^2-1}$ of them have a free vertex in $D$. Set
\begin{equation}
 \eta:=\eta_{\rm cl}/4,\qquad
 \epsilon_{\rm abs}:=\min\{\beta/4,\eta_{\rm cl}/(4K_1),a_*/(4K_2)\}.
 \label{eq:ordinary:absorber-initial-choices}
\end{equation}

Now fix $d,m_0$, set $q_0:=10(r+1)(m_0+1)^2$, and let $t_{\rm cl}$ be the
integer $t$ of Theorem~\ref{thm:simp:profile-finite-cleanup} with the
parameters of $\eta_{\rm cl}$ and with $q_0$ playing the role of $q$. Define
\begin{equation}
 K_{\rm tr}:=10r q_0^2+r t_{\rm cl}q_0,\qquad
 M:=5q_0+4K_{\rm tr}.
 \label{eq:ordinary:absorber-size}
\end{equation}
For the given $f$, define
$B_{\rm ex}:=f+(m_0+M)+4(m_0+M)^2$,
$B_*:=B_{\rm ex}+2q_0+K_{\rm tr}+4(2q_0+K_{\rm tr})^2$ and
$F_{\rm cl}:=(6d+1)(B_*+rq_0)+2B_*$. Let $k_0$ be given by
Theorem~\ref{thm:simp:profile-finite-cleanup} for the parameters of
$t_{\rm cl}$, with $F_{\rm cl}$ and $6d$ playing the roles of its parameters
$F_0$ and $\Delta_{\rm forb}$, and set
$n_0:=\lceil\max\{4(6d+3)B_*,2rk_0\}/\beta\rceil$, so that
$(6d+3)B_*\le\beta n/4$ and $\beta n/(2r)\ge k_0$ for $n\ge n_0$.

\paragraph{Choosing new vertices and paths.}
When choosing a new rim vertex, let $S\subseteq V$ and $J_{\rm hub}\subseteq U$
be the vertices to which it must be joined by rim edges and spokes,
respectively, with $|S|\le k_r$ and $|J_{\rm hub}|\le2$.
Let $X_{\rm old}\subseteq V$ contain all previously
specified rim vertices that must be avoided, and let $\mathcal F$
be the forbidden edges for this choice. Both have size at most $B_*$ in the constructions
below. Define $X_{\rm edge}:=\{x\in V:\{x,a\}\in\mathcal F \text{ for some }a\in S\cup J_{\rm hub}\}$. Then
$|X_{\rm edge}|\le2|\mathcal F|$. The available set is
$(N_R(S)\cap N_H(J_{\rm hub}))\setminus (I_V\cup X_{\rm old}\cup \Gamma_{F_{\pi,\le3d}}(X_{\rm old})\cup X_{\rm edge})$. By
\ref{item:ordinary-relative-absorber:row} its size is at least
\begin{equation}
 \beta n-|I_V|-(6d+1)|X_{\rm old}|-2|\mathcal F|
 \ge\beta n/2.
 \label{eq:ordinary:absorber-row-choice}
\end{equation}
For a prescribed set $T$ of at most $r+6$ rim vertices that is independent in $F_{\pi,\le3d}$, let $U_{\rm edge}:=\{u\in U:\{x,u\}\in\mathcal F \text{ for some }x\in T\}$. If
$U_{\rm old}$ is the set of at most $B_*$ hubs to avoid, then
\ref{item:ordinary-relative-absorber:hub} gives
\begin{equation}
 |(N_H(T)\cap U)\setminus(I_U\cup U_{\rm old}\cup U_{\rm edge})|
 \ge\beta n-|I_U|-|U_{\rm old}|-2|\mathcal F|
 \ge\beta n/2.
 \label{eq:ordinary:absorber-hub-choice}
\end{equation}
Empty sets of prescribed neighbors are allowed. For $T=\varnothing$,
\eqref{eq:ordinary:absorber-hub-choice} follows from
\ref{item:ordinary-relative-absorber:hub} applied to $\{x\}$ for any $x\in V$,
since $N_H(\varnothing)\cap U=U\supseteq N_H(x)$. The choices exclude
$\Gamma_{F_{\pi,\le3d}}(X_{\rm old})$ but not $\Gamma_{F_{\pi,\le3d}}(I_V)$. Only new edges must avoid
$\mathcal F$. The edges of $L$, or of $L_1$ and $L_2$ in Claim~\ref{clm:ordinary:rooted-transformer}, may belong to $\mathcal F$.

For distinct endpoints $x,y$ and a set $J_{\rm hub}$ of at most two hubs, we
can join $x$ to $y$ by a path of any length $2\le\ell\le r-1$ with all internal
vertices in $N_H(J_{\rm hub})$. We choose the first $\ell-2$ internal vertices
one by one in $N_H(J_{\rm hub})$ and in the rim neighborhood of the previous
vertex, starting from $x$. We choose the last one in
$N_R(z)\cap N_R(y)\cap N_H(J_{\rm hub})$, where $z$ is the previous vertex
($z=x$ if $\ell=2$). Each choice uses \eqref{eq:ordinary:absorber-row-choice}
with $x,y$ and the earlier vertices in $X_{\rm old}$. So the new internal
vertices are separated from one another and from all old rim vertices, and all
new edges avoid $\mathcal F$. If $x,y\in N_H(J_{\rm hub})$, the whole path lies
in $N_H(J_{\rm hub})$.

\begin{localclaim}
\label{clm:ordinary:two-factors}
Fix distinct $u,u'\in U$.
Let $Z\subseteq N_H(\{u,u'\})\setminus I_V$ satisfy
$r\mid|Z|$ and $|Z|\le rq_0$. Let $X\subseteq V$ and
$\mathcal F\subseteq\binom{V\cup U}{2}$ satisfy $|X|,|\mathcal F|\le B_*$
and $\{uz,u'z:z\in Z\}\cap\mathcal F=\varnothing$.
There is a set $S\subseteq N_H(\{u,u'\})\setminus(I_V\cup X\cup Z)$ of size $rt_{\rm cl}$ that is independent in $F_{\pi,\le3d}$ and $(3d,\pi)$-separated from $X\cup Z$, together with edge-disjoint $C_r$-factors $D^1$ on $S\cup Z$ and $D^2$ on $S$.
Every cycle of either factor belongs to $\mathcal C_{u,u'}$, the family
of $(3d,\pi)$-separated $r$-cycles in $R[N_H(\{u,u'\})]$. Each cycle of
$D^1$ meets $Z$ at most once.
The rim edges of both factors avoid $\mathcal F\cap\binom V2$, and
$\{uz,u'z:z\in S\cup Z\}$ is disjoint from $\mathcal F$.
\end{localclaim}
\begin{proof}
Let $T':=N_H(\{u,u'\})\setminus I_V$, so $Z\subseteq T'$ and
$\beta n/2\le|T'|\le n$. Let $\mathcal C'$ consist of the cycles
of $\mathcal C_{u,u'}$ contained in $T'$, and restrict $\phi_{u,u'}$ to this family.
By \eqref{eq:ordinary:absorber-initial-choices}, deleting $I_V$ removes
weight at most $K_1\epsilon_{\rm abs}\le\eta_{\rm cl}/4$ from the cycle sum at
each $v\in T'$ and at most $K_2\epsilon_{\rm abs}n^{r^2}\le a_*n^{r^2}/4$
labeled absorbers at each $X_0\in\tbinom{T'}r$. As $\eta=\eta_{\rm cl}/4$, this
gives
\begin{equation}
 \left|\sum_{C\in\mathcal C':v\in V(C)}\phi_{u,u'}(C)-1\right|
 \le3\eta_{\rm cl}/4\quad(v\in T'),\qquad
 |\mathcal A_{\mathcal C'}^{\mathfrak T_r}(X_0)|
 \ge(a_*/2)n^{r^2}\quad(X_0\in\tbinom{T'}r).
 \label{eq:ordinary:two-factor-input}
\end{equation}
By~\ref{item:ordinary-relative-absorber:common} and
\eqref{eq:ordinary:two-factor-input}, $\phi_{u,u'}|_{\mathcal C'}$ has cycle
weight and absorber estimates at scale $n$ with error $\eta_{\rm cl}$,
coefficient bound $B_{\omega}$ and absorber coefficient $a_*/2$, for
$\mathfrak T_r$. As $\beta n/(2r)\le k':=|T'|/r\le n$, the paragraph after
Definition~\ref{def:cycle:weight-absorber-estimates} with $\beta/(2r)$ playing the
role of $\lambda_0$ gives them at scale $k'$ with coefficient bound
$B_{\omega}(2r/\beta)^{r-1}=B_{\rm cl}$.
With $\bigcup\mathcal F$ the set of ends of the pairs in $\mathcal F$, let
$T_{\rm forb}:=T'\cap\bigl(X\cup Z\cup\Gamma_{F_{\pi,\le3d}}(X\cup Z)\cup\bigcup\mathcal F\bigr)$.
Then $|T_{\rm forb}|\le(6d+1)(|X|+|Z|)+2|\mathcal F|\le F_{\rm cl}$.
We apply Theorem~\ref{thm:simp:profile-finite-cleanup} with the parameters of
$t_{\rm cl}$, with $F_{\rm cl}$ and $6d$ playing the roles of its parameters
$F_0$ and $\Delta_{\rm forb}$, and with $k'$, $T'$, $\mathcal C'$,
$\phi_{u,u'}|_{\mathcal C'}$, $T_{\rm forb}$, $F_{\pi,\le3d}[T']$ and $|Z|/r$ playing the
roles of $k$, $V_1$, $\mathcal C$, $\phi$, $T_{\rm forb}$, $J_0$ and $z$. This is
possible, as $rk'=|T'|$, $|Z|/r\le q_0$ is an integer and
$k'\ge\beta n/(2r)\ge k_0$. It gives an independent
set $S$ of $F_{\pi,\le3d}[T']$ of size $rt_{\rm cl}$, disjoint from $Z\cup T_{\rm forb}$,
and edge-disjoint factors $D^2$ on $S$ and $D^1$ on $S\cup Z$ from
$\mathcal C'$, the factors called $D^0$ and $D^1$ in the theorem, each cycle of $D^1$ meeting $Z$ at most once. So every rim edge
of either factor has an end in $S$. As $S$ avoids $T_{\rm forb}$, it is
$(3d,\pi)$-separated from $X\cup Z$ and contains no end of a pair in
$\mathcal F$. Hence neither the rim edges of the factors nor the spokes from
$u$ and $u'$ to $S$ lie in $\mathcal F$. The spokes from these hubs to $Z$
avoid $\mathcal F$ by hypothesis.
\end{proof}

\paragraph{Five graphs and four homomorphisms.}
Write $L=(V_L,U_L,R_L,H_L)$, and set $e_R:=e(R_L)$ and $e_H:=e(H_L)$. Wheel
divisibility gives $e_R=e_H$ and $r\mid e_H$. If $e_R=0$, take the empty
absorber. Otherwise, let $J$ be a union of $e_R/r$ vertex-disjoint $r$-wheels
on a new vertex set, with the same rim and spoke edge counts as $L$. We
specify the following constructions before choosing their new vertices in
$(R,H)$.

For each edge occurrence $e$ of an extended graph $\Lambda$, fix a rim endpoint
$x$ of $e$. Attaching to each $e$ an $r$-wheel through its $x$ whose other
vertices are new gives $\Lambda_{\rm att}$, so $\Lambda_{\rm att}-\Lambda$ is a
union of edge-disjoint wheels. The \emph{expansion} of $e$ uses instead a new
disjoint wheel $\widehat W_e$. For a rim edge $e=xy$ it replaces $xy$ and a rim edge
$x'y'$ of $\widehat W_e$ by $xy',yx'$. For a spoke $e=xu$ it replaces $xu$ and a spoke
$x'u'$ of $\widehat W_e$ by $xu',x'u$. Expanding every edge occurrence gives
$\Lambda_{\rm exp}$, and the replacements preserve all rim and spoke degrees of
the disjoint union of $\Lambda$ and the added wheels. The identity on $\Lambda$,
with an isomorphism from each $\widehat W_e$ onto the wheel attached to $e$ that sends
$x'$ to $x$, is a part-preserving edge-bijective homomorphism
$\Lambda_{\rm exp}\to\Lambda_{\rm att}$. It maps the two replacement edges to
$e$ and to the image of $x'y'$ or $x'u'$, and no other edges are identified.

We take vertex-disjoint copies $L'$ and $J'$ of $L$ and $J$ on new vertices,
with copied fixed endpoints, and form their expansions.
Let $\Gamma$ be the expansion of the multigraph consisting of $e_R$
loops at a new rim vertex $v_0$ and $e_H$ copies of $v_0u_0$, where $u_0$
is a new hub, with a separate new wheel for each edge occurrence. Loops occur only
here and in the proof of Theorem~\ref{thm:new:marked-relative-absorber} (Section~\ref{subsec:notation:graphs}). The
expansions delete all the loops and spoke occurrences, and every remaining
edge meets a vertex of its wheel, so $\Gamma$ is simple. At $v_0$ and $u_0$,
\begingroup\displaywidowpenalty=10000
\begin{equation*}
 d_{R_\Gamma}(v_0)=2e_R=2e_H=2d_{H_\Gamma}(v_0),\qquad
 d_{H_\Gamma}(u_0)=e_H\in r\mathbb Z.
\end{equation*}\endgroup
The other vertices keep their wheel degrees, so $\Gamma$ is
$r$-wheel-divisible. Sending the rim vertices of $L'$ to $v_0$ and its hubs to
$u_0$, and matching expansion wheels edge by edge, gives a part-preserving,
edge-bijective homomorphism $L'_{\rm exp}\to\Gamma$. The same edge counts give
such a map from $J'_{\rm exp}$.
Together with the maps
$L'_{\rm exp}\to L_{\rm att}$ and $J'_{\rm exp}\to J_{\rm att}$, this gives
\begin{equation}
 L_{\rm att}\longleftarrow L'_{\rm exp}
 \longrightarrow\Gamma\longleftarrow J'_{\rm exp}
 \longrightarrow J_{\rm att}.
  \label{eq:ordinary:four-maps}
\end{equation}
These five graphs have pairwise disjoint vertex sets, only $L_{\rm att}$
contains $L$, and all of them are $r$-wheel-divisible.
Since $e_R=e_H\le m_0^2$, $|V(J)|=(r+1)e_R/r$, and each
attachment or expansion adds at most $r+1$ vertices per edge,
each of the five graphs has at most $q_0$ vertices.

\paragraph{Embedding the five graphs.}
We keep $L$ fixed and choose every new rim vertex separated from every
vertex of $V_L$ and from all previous new rim vertices. New rim vertices avoid
$I_V$, new hubs avoid $I_U$, and all new vertices avoid $I_0$. All new edges
avoid $F_0$, while an edge of $L$ may belong to $F_0$. The other exclusions consist
of $I_0$, $F_0$ and the earlier vertices and edges. As the five graphs have at
most $5q_0\le M$ vertices, each kind of exclusion has size at most
$B_{\rm ex}\le B_*$, so \eqref{eq:ordinary:absorber-row-choice} and
\eqref{eq:ordinary:absorber-hub-choice} justify the choices below.

To embed a wheel through one prescribed rim vertex $x$, we choose a new rim
neighbor $y$, join $y$ back to $x$ by a path of length $r-1$ by the path
construction above, and choose a new common hub for the $r$ separated rim
vertices. This embeds the attachment wheels. For each wheel of $J$, we first
choose $x$ by \eqref{eq:ordinary:absorber-row-choice} with no prescribed
neighbors and embed the wheel in the same way, and then its attachments. Thus
$L_{\rm att}$ and $J_{\rm att}$ are embedded on disjoint vertex sets.

We choose distinct new vertices of $V\cup U$ for the vertices of $L',J'$ and for
$v_0,u_0$, respecting their parts. The expansion deletes the original edges
and the edge $x'y'$ or $x'u'$ of each $\widehat W_e$, so their images need not be edges
of $R$ or $H$. For a rim edge $xy$ to be expanded, allowing $x=y$, we choose new
$y'\in N_R(x)$ and $x'\in N_R(y)$, a path of length $r-1$ from $x'$ to $y'$,
and a new common hub for its $r$ vertices. For a spoke $xu$, we choose a new
$u'\in N_H(x)$, a new $x'\in N_H(u)$ and a new $y'\in N_R(x')\cap N_H(u')$, and
join $y'$ to $x'$ by a path of length $r-1$ whose internal vertices lie in
$N_H(u')$. With hub $u'$, this path and $x'y'$ form $\widehat W_e$ without its spoke
$x'u'$. Each new rim vertex has at most two
prescribed rim neighbors and at most two prescribed hubs. Separate new vertices for each edge
occurrence give distinct edges for parallel pairs.

The five embedded graphs are pairwise vertex-disjoint. Every rim edge has
separated endpoints by the hypothesis on $R$, and every new rim vertex is
separated from all other rim vertices. The source of each map $\psi$ in
\eqref{eq:ordinary:four-maps} is $L'_{\rm exp}$ or $J'_{\rm exp}$, whose
vertices are all new. So for each rim edge $vw$ of the source,
\begin{equation}
 E\bigl(F_{\pi,\le3d}[\{v,w,\psi(v),\psi(w)\}]\bigr)=\varnothing.
 \label{eq:ordinary:edgewise-root-separation}
\end{equation}

\begin{localclaim}
\label{clm:ordinary:rooted-transformer}
Let $L_i=(V_i,U_i,R_i,H_i)$, $i=1,2$, be vertex-disjoint extended
subgraphs of $(R,H)$ with at most $q_0$ vertices each. Suppose $L_1$
is $r$-wheel-divisible and $\psi:L_1\to L_2$ is a part-preserving,
edge-bijective homomorphism with
$E(F_{\pi,\le3d}[\{v,w,\psi(v),\psi(w)\}])=\varnothing$ for every $vw\in E(R_1)$.
Let $X_{\rm ex}\subseteq V\cup U$ and
$\mathcal F_{\rm ex}\subseteq\binom{V\cup U}{2}$ satisfy
$|X_{\rm ex}|+|\mathcal F_{\rm ex}|\le B_{\rm ex}$.
There is an $r$-wheel transformer $T\subseteq(R,H)$ between $L_1$ and $L_2$ such that,
with $N_T:=V(T)\setminus V(L_1\cup L_2)$,
\begin{equation*}
 |N_T|\le K_{\rm tr},\qquad
 N_T\cap(I_V\cup I_U\cup X_{\rm ex})=\varnothing,\qquad
 E(T)\cap\mathcal F_{\rm ex}=\varnothing,\qquad
 E(T[V(L_1\cup L_2)])=\varnothing.
\end{equation*}
The set $N_T\cap V$ is $(3d,\pi)$-separated and is $(3d,\pi)$-separated
from $V_1\cup V_2$. We allow $X_{\rm ex}$ to meet $V(L_1\cup L_2)$
and $\mathcal F_{\rm ex}$ to meet $E(L_1)\cup E(L_2)$.
\end{localclaim}
\begin{proof}
For each edge $e$ of $L_1$ we build two wheels $W_e$ and $W'_e$ that contain
$e$ and $\psi(e)$, respectively, and share their new vertices. Further pairs of
wheels through the rim vertices of $L_1$ and their images cancel the remaining differences at these vertices,
and at each nonisolated hub $u$ of $L_1$ the spokes from $u$ to the paths chosen for the
spokes at $u$ are moved to $\psi(u)$ by two cycle factors from Claim~\ref{clm:ordinary:two-factors}, with the hubs $u$ and $\psi(u)$ interchanged between the two decompositions. The construction is the same for all $r\ge3$,
except for the choice of short paths when $r\in\{3,4\}$.

Isolated vertices are omitted when indexing edges, but remain among the vertices of $L_1\cup L_2$
avoided by new vertices. Every new vertex avoids $I_V,I_U,X_{\rm ex}$ and all
earlier vertices. When choosing a new rim vertex, we include $V_1\cup V_2$,
$X_{\rm ex}\cap V$ and the earlier new rim vertices in $X_{\rm old}$. For
each choice of a new rim vertex or hub, the forbidden-edge set contains $\mathcal F_{\rm ex}$, all edges of $L_1$ and $L_2$ and the edges
already constructed, but the edges of $L_1$ and $L_2$ themselves need not avoid
$\mathcal F_{\rm ex}$. At most $K_{\rm tr}$ new vertices are chosen (see the
count at the end of the proof), so both exclusion sizes are at most $B_*$, and
\eqref{eq:ordinary:absorber-row-choice} and \eqref{eq:ordinary:absorber-hub-choice} apply.

\paragraph{The wheel pairs.}
For a nonisolated $v\in V_1$ set $d_v:=d_{R_1}(v)=2d_{H_1}(v)\ge2$, enumerate
the rim edges at $v$ as $e_1^v,\ldots,e_{d_v}^v$, and read indices at $v$
modulo $d_v$. Each spoke at $v$ will get a path with two endpoints, and we fix
in advance an enumeration $z_1^v,\ldots,z_{d_v}^v$ of these $2d_{H_1}(v)=d_v$
endpoints.

For each $e=vw\in E(R_1)$ choose a path $P_e$ on $r-2$ new rim vertices whose
first vertex $a_e^v$ is adjacent in $R$ to $v,\psi(v)$ and whose last vertex
$a_e^w$ is adjacent to $w,\psi(w)$. For $r\ge5$, choose $a_e^v$ and $a_e^w$ by
\eqref{eq:ordinary:absorber-row-choice} and join them by a path of length $r-3$ by the path construction, with no
prescribed hub. For $r=4$, choose $a_e^v$ and then
$a_e^w\in N_R(a_e^v)\cap N_R(w)\cap N_R(\psi(w))$, using $k_4=3$. For $r=3$, the
path $P_e$ is a single vertex $a_e^v=a_e^w\in N_R(\{v,w,\psi(v),\psi(w)\})$,
chosen using $k_3=4$. Let $x_i^v:=a_{e_i^v}^v$.

For each $e=vu\in E(H_1)$ choose a path $P_e$ of length $r-2$ on $r-1$ new rim
vertices in $N_H(u)\cap N_H(\psi(u))$, with both endpoints in
$N_R(v)\cap N_R(\psi(v))$. For $r\ge4$, choose the endpoints by \eqref{eq:ordinary:absorber-row-choice} with
$S=\{v,\psi(v)\}$ and $J_{\rm hub}=\{u,\psi(u)\}$, and join them by the path
construction with the same $J_{\rm hub}$. For $r=3$, $P_e$ is an edge
$z_i^vz_j^v$, where $i,j$ are the indices of its endpoints in the enumeration,
and we choose $z_i^v\in N_R(x_i^v)$ and then
$z_j^v\in N_R(x_j^v)\cap N_R(z_i^v)$, so that the paths from $x_i^v$ to $z_i^v$
and from $x_j^v$ to $z_j^v$ below can be single edges. Each of these choices has
at most four prescribed rim neighbors, so \eqref{eq:ordinary:absorber-row-choice} applies with $k_3=4$. Let $W_e$ be the wheel obtained by adding the rim vertex $v$ and the hub
$u$ to $P_e$, and let $W'_e$ use $\psi(v),\psi(u)$ instead. All the paths $P_e$
have disjoint vertex sets.

For a rim edge $e=vw=e_i^v=e_\ell^w$, we choose a distinct new hub
$h_e$ adjacent to every vertex of
\begin{equation*}
 V(P_e)\cup\{v,w,\psi(v),\psi(w),
             x_{i+1}^v,z_{i+1}^v,x_{\ell+1}^w,z_{\ell+1}^w\}.
\end{equation*}
This set has at most $r+6$ vertices. By the hypothesis of the claim,
$\{v,w,\psi(v),\psi(w)\}$ is independent in $F_{\pi,\le3d}$, and all other vertices are new
and separated from $V_1\cup V_2$ and from one another. Thus \eqref{eq:ordinary:absorber-hub-choice} supplies $h_e$.
Let $W_e,W'_e$ have hub $h_e$ and rim edge sets
$E(P_e)\cup\{va_e^v,wa_e^w,vw\}$ and
$E(P_e)\cup\{\psi(v)a_e^v,\psi(w)a_e^w,\psi(v)\psi(w)\}$, respectively.
We set $y_{i+1}^v:=h_{e_i^v}$ for every $v,i$.

The rim-edge and spoke constructions of $W_e,W'_e$ are illustrated in
Figure~\ref{fig:ordinary:transformer-wheel-pairs}.
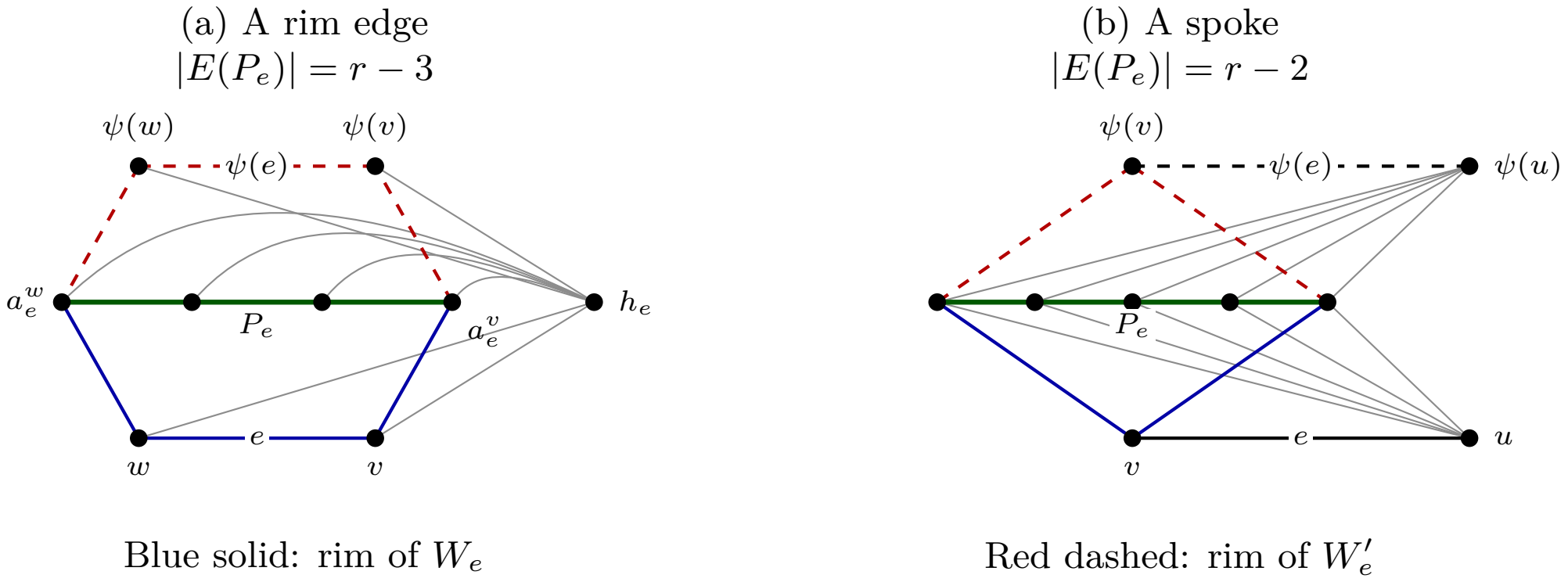
\begin{figure}[htbp]
\centering
\begin{tikzpicture}[x=1cm,y=1cm,font=\small,>=stealth,
 dot/.style={circle,fill=black,inner sep=1.5pt},
 first/.style={blue!65!black,thick},
 second/.style={red!70!black,thick,dashed},
 shared/.style={green!35!black,very thick},
 spoke/.style={black!45,thin},
 tag/.style={fill=white,inner sep=1pt,font=\scriptsize}]
\begin{scope}[shift={(0,0)},font=\scriptsize]
\coordinate (p0) at (-1.6500,0);
\coordinate (p1) at (-0.5500,0);
\coordinate (p2) at (0.5500,0);
\coordinate (p3) at (1.6500,0);
\coordinate (v) at (1,-1.15); \coordinate (w) at (-1,-1.15);
\coordinate (vp) at (1,1.15); \coordinate (wp) at (-1,1.15);
\coordinate (h) at (2.85,0);
\draw[spoke] (p0) to[out=45,in=155] (h);
\draw[spoke] (p1) to[out=49,in=157] (h);
\draw[spoke] (p2) to[out=53,in=159] (h);
\draw[spoke] (p3) to[out=57,in=161] (h);
\draw[spoke] (v)--(h);
\draw[spoke] (w)--(h);
\draw[spoke] (vp)--(h);
\draw[spoke] (wp)--(h);
\draw[first] (v)--(w);
\draw[first] (w)--(p0);
\draw[first] (p3)--(v);
\draw[second] (vp)--(wp);
\draw[second] (wp)--(p0);
\draw[second] (p3)--(vp);
\node[dot,label=right:$h_e$] at (h) {};
\node[dot,label=below:$ v $] at (v) {};
\node[dot,label=below:$ w $] at (w) {};
\node[dot,label=above:$ \psi(v) $] at (vp) {};
\node[dot,label=above:$ \psi(w) $] at (wp) {};
\path (v)--(w) node[tag,midway] {$e$};\path (vp)--(wp) node[tag,midway] {$\psi(e)$};
\draw[shared] (p0)--(p1);
\draw[shared] (p1)--(p2);
\draw[shared] (p2)--(p3);
\node[dot] at (p0) {};
\node[dot] at (p1) {};
\node[dot] at (p2) {};
\node[dot] at (p3) {};
\node[left] at (p0) {$a_e^w$};\node[below right] at (p3) {$a_e^v$};
\node[tag,below] at (0,-.05) {$P_e$};
\end{scope}
\begin{scope}[shift={(7.4,0)},font=\scriptsize]
\coordinate (p0) at (-1.6500,0);
\coordinate (p1) at (-0.8250,0);
\coordinate (p2) at (0.0000,0);
\coordinate (p3) at (0.8250,0);
\coordinate (p4) at (1.6500,0);
\coordinate (v) at (0,-1.15); \coordinate (vp) at (0,1.15);
\coordinate (h) at (2.85,-1.15); \coordinate (hp) at (2.85,1.15);
\draw[spoke] (p0)--(h);
\draw[spoke] (p0)--(hp);
\draw[spoke] (p1)--(h);
\draw[spoke] (p1)--(hp);
\draw[spoke] (p2)--(h);
\draw[spoke] (p2)--(hp);
\draw[spoke] (p3)--(h);
\draw[spoke] (p3)--(hp);
\draw[spoke] (p4)--(h);
\draw[spoke] (p4)--(hp);
\draw[black,thick] (v)--(h);\draw[black,thick,dashed] (vp)--(hp);
\draw[first] (v)--(p0);
\draw[first] (p4)--(v);
\draw[second] (vp)--(p0);
\draw[second] (p4)--(vp);
\node[dot,label=below:$ v $] at (v) {};
\node[dot,label=above:$ \psi(v) $] at (vp) {};
\node[dot,label=right:$ u $] at (h) {};
\node[dot,label=right:$ \psi(u) $] at (hp) {};
\path (v)--(h) node[tag,midway] {$e$};\path (vp)--(hp) node[tag,midway] {$\psi(e)$};
\draw[shared] (p0)--(p1);
\draw[shared] (p1)--(p2);
\draw[shared] (p2)--(p3);
\draw[shared] (p3)--(p4);
\node[dot] at (p0) {};
\node[dot] at (p1) {};
\node[dot] at (p2) {};
\node[dot] at (p3) {};
\node[dot] at (p4) {};
\node[tag,below] at (0,-.05) {$P_e$};
\end{scope}
\node[align=center] at (.4,2.15) {(a) A rim edge\\$|E(P_e)|=r-3$};
\node[align=center] at (7.8,2.15) {(b) A spoke\\$|E(P_e)|=r-2$};
\node at (.4,-2.15) {Blue solid: rim of $W_e$};
\node at (7.8,-2.15) {Red dashed: rim of $W'_e$};

\end{tikzpicture}
\caption{The wheel pairs in the ordinary transformer, illustrated with $r=6$.
For a rim edge the two wheels share $P_e$, the hub $h_e$, and the
spokes from $P_e$ to $h_e$. For a spoke they share $P_e$ but have
hubs $u$ and $\psi(u)$.}
\label{fig:ordinary:transformer-wheel-pairs}
\end{figure}

For all $v,j$, neither $x_j^vy_j^v$ nor $z_j^vy_j^v$ belongs to a wheel $W_e$
or $W'_e$. Indeed $y_j^v=h_{e_{j-1}^v}$, and $P_{e_{j-1}^v}$ is disjoint from
both $P_{e_j^v}$ and the path containing $z_j^v$, as $j-1\ne j$ modulo $d_v$.
We join $x_j^v$ to $z_j^v$ by a path of length $r-2$ with new internal vertices
in $N_H(y_j^v)$, for $r\ge4$ by the path construction with this one hub, and for
$r=3$ by the edge $x_j^vz_j^v$, which lies in $R$ by the choice of $z_j^v$. Let $Q_j^v,Q_j^{\prime v}$ be the wheels obtained by
adjoining $v,\psi(v)$, respectively, as the remaining rim vertex, with hub
$y_j^v$.

For each nonisolated $u\in U_1$, let $Z_u:=\bigcup_{e\in E(H_1):\,u\in e}V(P_e)$.
The sets $Z_u$ are pairwise disjoint. Moreover,
\begin{equation*}
 |Z_u|=(r-1)d_{H_1}(u)\le rq_0,\qquad r\mid|Z_u|,\qquad
 Z_u\subseteq N_H(\{u,\psi(u)\})\setminus I_V.
\end{equation*}
We apply Claim~\ref{clm:ordinary:two-factors} to each such $u$ in turn, with
$\psi(u)$ and $Z_u$ playing the roles of $u'$ and $Z$, with $X$ consisting of
$V_1\cup V_2$, $X_{\rm ex}\cap V$ and every rim vertex used so far, and with
$\mathcal F$ consisting of $\mathcal F_{\rm ex}$ and all rim edges already used,
including the edges of $R_1$ and $R_2$. These sets have size at most $B_*$. The two spokes
at each $z\in Z_u$ avoid $\mathcal F_{\rm ex}$ by the path choices, and the
added rim edges do not forbid them. The claim gives $S_u$ and edge-disjoint
factors $D_u^1,D_u^2$ on $S_u\cup Z_u$ and $S_u$, respectively, with every
cycle of $D_u^1$ meeting $Z_u$ at most once. Let $B_u^i$ be the family of
wheels with rims in $D_u^i$ and hub $u$, and let $B_u^{\prime i}$ use the hub
$\psi(u)$. The sets $S_u\cup Z_u$ are pairwise disjoint as $u$ varies.

\paragraph{The two decompositions.}
Write $\mathbf1_A$ for the indicator vector of an edge set $A$, let
$\chi_G:=\mathbf1_{E(G)}$ for a wheel or graph $G$, and let
$\chi_{\mathcal A}:=\sum_{W\in\mathcal A}\chi_W$ for a family $\mathcal A$ of
wheels. For $v\in V_1$ and a new common neighbor $x$ of
$v$ and $\psi(v)$, let
$\partial_v(x):=\mathbf1_{vx}-\mathbf1_{\psi(v)x}$. For a rim edge $e=vw$ and
for a spoke $e=vu$, respectively,
\begin{equation*}
 \begin{aligned}
 \chi_{W_e}-\chi_{W'_e}&=\mathbf1_e-\mathbf1_{\psi(e)}
   +\partial_v(a_e^v)+\partial_w(a_e^w)+\partial_v(h_e)+\partial_w(h_e),\\
 \chi_{W_e}-\chi_{W'_e}&=\mathbf1_e-\mathbf1_{\psi(e)}
   +\textstyle\sum_{z}\partial_v(z)
   +\sum_{z\in V(P_e)}(\mathbf1_{uz}-\mathbf1_{\psi(u)z}),
 \end{aligned}
\end{equation*}
where the terms $\partial_v(z)$ are summed over the two endpoints $z$ of $P_e$, and
$\chi_{Q_j^v}-\chi_{Q_j^{\prime v}}=\partial_v(x_j^v)+\partial_v(z_j^v)+\partial_v(y_j^v)$.
Over the edges at $v$, the terms $\partial_v(a_e^v)$, the endpoint terms and the
terms $\partial_v(h_e)$ are the terms $\partial_v(x_j^v)$, $\partial_v(z_j^v)$
and $\partial_v(y_j^v)$, $j\in[d_v]$. Edge-bijectivity gives
$\sum_e\mathbf1_{\psi(e)}=\chi_{L_2}$ even when $\psi$ identifies nonadjacent
vertices of $L_1$. Summing therefore gives
\begin{equation*}
 \sum_{e\in E(L_1)}\bigl(\chi_{W_e}-\chi_{W'_e}\bigr)
 -\sum_{v,j}\bigl(\chi_{Q_j^v}-\chi_{Q_j^{\prime v}}\bigr)
 =\chi_{L_1}-\chi_{L_2}+\sum_u\sum_{z\in Z_u}(\mathbf1_{uz}-\mathbf1_{\psi(u)z}).
\end{equation*}
The two lifts of each factor have the same rim edges, and the spokes on $S_u$
cancel, so
\begin{equation*}
 \chi_{B_u^1}+\chi_{B_u^{\prime2}}-\chi_{B_u^{\prime1}}-\chi_{B_u^2}
 =\sum_{z\in Z_u}(\mathbf1_{uz}-\mathbf1_{\psi(u)z}).
\end{equation*}
Hence the families
\begin{equation*}
\mathcal D:=\{W_e\}_e\cup\{Q_j^{\prime v}\}_{v,j} \cup\bigcup_u(B_u^{\prime1}\cup B_u^2),\qquad \mathcal
D':=\{W'_e\}_e\cup\{Q_j^v\}_{v,j} \cup\bigcup_u(B_u^1\cup B_u^{\prime2})
\end{equation*}
satisfy $\chi_{\mathcal D}-\chi_{\mathcal D'}=\chi_{L_1}-\chi_{L_2}$.

The family $\mathcal D$ is edge-disjoint, also when $\psi$ is not vertex-injective. In
$\mathcal D$, the paths $P_e$ have disjoint vertex sets, and the hubs $h_e$ are
distinct. The only vertex of $L_1\cup L_2$ in $Q_j^{\prime v}$ is $\psi(v)\in V_2$, whereas
the wheels $W_e$ meet $L_1\cup L_2$ only in $V_1\cup U_1$, so no $W_e$ contains an edge of
$Q_j^{\prime v}$ at $\psi(v)$. The spokes $x_j^vy_j^v,z_j^vy_j^v$ of
$Q_j^{\prime v}$ avoid all $W_e$, as shown above. Every other edge of
$Q_j^{\prime v}$ meets a new internal vertex of the path from $x_j^v$ to
$z_j^v$, except for $r=3$, where it is the edge $x_j^vz_j^v$. No $W_e$ contains
such an edge, since it joins a vertex of a rim-edge path to an endpoint of a
spoke path, and these edges are distinct, because $z_j^v$ determines $v$ and
$j$. If $h_e$, for $e=vw=e_i^v=e_\ell^w$, is the hub of both
$Q_{i+1}^{\prime v}$ and $Q_{\ell+1}^{\prime w}$, these wheels meet $L_2$ in the distinct vertices $\psi(v)$ and $\psi(w)$, as
$\psi(e)$ is an edge of the loopless graph $R_2$, and their path endpoints are
distinct. For $r\ge4$ this holds as the vertices $x_j^v$ are distinct. For $r=3$
we use that $e$ is the only rim edge of $L_1$ incident with both $v$ and $w$. So
$e_{i+1}^v\ne e_{\ell+1}^w$ and $e_{i-1}^v\ne e_{\ell-1}^w$. The first gives
$x_{i+1}^v\ne x_{\ell+1}^w$. By the second, the two wheels $Q_i^{\prime v}$ and
$Q_\ell^{\prime w}$ through the vertex $x_i^v=x_\ell^w=a_e^v$ have distinct hubs,
and their rim edges at this vertex go to $\psi(v),z_i^v$ and
$\psi(w),z_\ell^w$, four distinct vertices. The wheels in
$B_u^{\prime1}$ use hub $\psi(u)$ on $Z_u$, whereas the wheels $W_e$ for the
spokes $e$ at $u$ use hub $u$. The spokes on $S_u$ are new, every rim edge of
$D_u^1$ or $D_u^2$ meets $S_u$, the two factors are edge-disjoint, and the sets
$S_u\cup Z_u$ are disjoint for distinct $u$, even if their images under $\psi$
coincide. This proves that $\mathcal D$ is edge-disjoint, that is,
$\chi_{\mathcal D}\le1$, as $\chi_{\mathcal D}$ counts multiplicities.
Each edge $e$ of $L_1$ lies in $W_e$, and every other edge of a wheel of
$\mathcal D$ has a new endpoint. So $\mathcal D$ covers every edge of $L_1$ once
and no edge of $L_2$. As $E(L_1)\cap E(L_2)=\varnothing$, the identity shows
that $\chi_{\mathcal D'}=\chi_{\mathcal D}-\chi_{L_1}+\chi_{L_2}$ is $1-1=0$
on $E(L_1)$, $0+1=1$ on $E(L_2)$ and $\chi_{\mathcal D}\le1$ elsewhere. So $\mathcal D'$ is edge-disjoint and covers every edge of $L_2$
once and no edge of $L_1$. Therefore
$T:=\bigcup\mathcal D-L_1=\bigcup\mathcal D'-L_2$ is a simple graph, the
two families decompose $T\cup L_1$ and $T\cup L_2$, and every edge of $T$ has a
new endpoint.

\paragraph{The size of the transformer and avoidance of forbidden sets.}
Set $m:=e(R_1)=e(H_1)\le q_0^2$. The rim-edge paths, the spoke paths, the
internal vertices of the paths of the wheels $Q_j^v$, and the hubs $h_e$ use at
most $(r-2)m$, $(r-1)m$, $2(r-3)m$ and $m$ vertices, respectively. There are at
most $q_0$ factor sets $S_u$, each of size $rt_{\rm cl}$. So at most
$10r q_0^2+rt_{\rm cl}q_0=K_{\rm tr}$ new vertices are used. This also validates
the exclusion bounds used above: the external exclusions contribute at most
$B_{\rm ex}$, the vertices of $L_1\cup L_2$ and the new vertices at most $2q_0+K_{\rm tr}$, and all
edges on these vertices at most $4(2q_0+K_{\rm tr})^2$.

The edges of $T$ in the wheels $W_e,W'_e,Q_j^v,Q_j^{\prime v}$ avoid
$\mathcal F_{\rm ex}$ by the vertex and hub choices. Claim~\ref{clm:ordinary:two-factors} gives the same for the
rims of $D_u^1,D_u^2$ and the spokes of their lifts to $u$ and $\psi(u)$. The
choices by \eqref{eq:ordinary:absorber-row-choice} and the separation conclusion of Claim~\ref{clm:ordinary:two-factors} make the new rim vertices
separated from one another and from $V_1\cup V_2$. This proves the claim.
\end{proof}

\paragraph{Assembling the absorber.}
Let $\mathcal G_5$ be the union of the five embedded graphs in
\eqref{eq:ordinary:four-maps}. We apply
Claim~\ref{clm:ordinary:rooted-transformer} to the four maps in that
display, in order, obtaining $T_1,\ldots,T_4$. At step $j$, define
\begin{equation*}
 X_{\rm ex} := I_0\cup V(\mathcal G_5)\cup\bigcup_{h<j}V(T_h),\qquad
 \mathcal F_{\rm ex} := F_0\cup E(\mathcal G_5)\cup\bigcup_{h<j}E(T_h).
\end{equation*}
The set $V(\mathcal G_5)\cup\bigcup_{h<j}V(T_h)$ has at most
$5q_0+3K_{\rm tr}\le M$ vertices, and $E(\mathcal G_5)\cup\bigcup_{h<j}E(T_h)$
lies on it. As $|I_0|+|F_0|\le f$, this gives
$|X_{\rm ex}|+|\mathcal F_{\rm ex}|\le f+M+M^2\le B_{\rm ex}$. Each source has order at most $q_0$,
is $r$-wheel-divisible, and satisfies
\eqref{eq:ordinary:edgewise-root-separation} with its image.
Thus every hypothesis of the claim holds at each application.
New transformer vertices avoid the five graphs and the earlier
transformers, and their edges avoid all earlier edges. In particular,
the edge sets of the nine graphs in $A_L:=(L_{\rm att}-L)\cup T_1\cup L'_{\rm exp}\cup T_2\cup\Gamma \cup T_3\cup J'_{\rm exp}\cup T_4\cup J_{\rm att}$
are pairwise disjoint.
A wheel decomposition of $A_L$ is obtained from
\begin{equation*}
L_{\rm att}-L,\quad T_1\cup L'_{\rm exp},\quad
 T_2\cup\Gamma,\quad T_3\cup J'_{\rm exp},\quad T_4\cup J_{\rm att}.
\end{equation*}
The first graph is the union of the attachment wheels. Each of the
other four has a wheel decomposition by
Claim~\ref{clm:ordinary:rooted-transformer}.
A wheel decomposition of $A_L\cup L$ is obtained from
\begin{equation*}
L_{\rm att}\cup T_1,\quad L'_{\rm exp}\cup T_2,\quad
 \Gamma\cup T_3,\quad J'_{\rm exp}\cup T_4,\quad J_{\rm att}.
\end{equation*}
The first four graphs have wheel decompositions by the same claim,
and $J_{\rm att}$ is a union of edge-disjoint wheels. Each display partitions the indicated edge set.

Only $L_{\rm att}$ among the five graphs meets $V(L)$,
and every edge of $L_{\rm att}-L$ has a new endpoint.
Every transformer edge has an endpoint outside the five graphs.
Consequently $E(A_L[V(L)])=\varnothing$, and $A_L$ is edge-disjoint
from $L$. All newly constructed edges avoid $F_0$, and all new
vertices avoid $I_V\cup I_U\cup I_0$.
There are at most $5q_0$ vertices in the five graphs and at most
$4K_{\rm tr}$ new transformer vertices, giving the bound $M$ in
\eqref{eq:ordinary:absorber-size}.
This proves the theorem.
\end{proof}

\section{Covering the spokes at a prescribed hub by marked wheels}
\label{sec:new:hub-factors}

This section concerns cycle factors that cover the spokes at one hub.
Lemma~\ref{lem:completion:marked-cover-down} is applied to three nested pairs
of rim-vertex and hub sets. The first two are consecutive levels of the vortex
(Definition~\ref{gls:vortex}), and the third is the next level, or the empty pair at the
last step.
Lemma~\ref{lem:local:marked-hub-absorbers} bounds the paired absorbers
\eqref{eq:paired-absorbers:two-classes} at a hub from below by the numbers of
one-hub cycles and of common paths. It serves the transformers of
Theorem~\ref{thm:new:marked-relative-absorber} and, with
Lemma~\ref{lem:new:bernoulli-factor}, the hubs of the first level outside
the second in Lemma~\ref{lem:completion:marked-cover-down}.
Lemma~\ref{lem:completion:marked-hub-factor} gives an exact factor on the whole
spoke neighborhood of a hub, used there for the hubs of the third pair.

Let $c\ge8$ and $b\ge0$ be integers, let $V,U$ be disjoint finite sets, let $\pi$ be a
permutation of $V$, and let
$\mathcal Q=(R^0,R^K,H^0,H^K)$ be a typed extended graph on $(V,U,\pi)$.
For $w\in U$, let $Y:=N_{H^K}(w)$ and $O:=N_{H^0}(w)$. A cycle $C$ with
$(C,w)\in\mathcal W_c^K(\mathcal Q)$ has one marked arc with head in $Y$ and all
its other vertices in $O$. So covering the spokes at $w$ by such wheels needs
$|O|=(c-1)|Y|$, but no divisibility condition on the arc graphs.

For\phantomsection\label{gls:one-hub-marked-cycle-and-common-path-families} distinct $v,v'\in V$ and $j\in\{0,K\}$, we write
$\mathcal C(w):=\mathcal C(w,w)$ and $\mathcal F_j(v,v';w):=\mathcal F_j(v,v';w,w)$
for the families of Definition~\ref{def:marked:common-paths}, and call these the
\emph{one-hub} families at $w$. The family $\mathcal C(w)$ consists of the cycles $C$ with
$(C,w)\in\mathcal W_c^K(\mathcal Q)$ such that $V(C)$ is $(b,\pi)$-separated. A tuple
$\mathbf z=(z_1,\ldots,z_{c-1})$ of $\mathcal F_j(v,v';w)$ is $(b,\pi)$-separated,
and its entry set is $(b,\pi)$-separated from $\{v,v'\}$. Its two rooted cycles
$C_j(v,\mathbf z)$ and $C_j(v',\mathbf z)$ through the common path
$z_1\cdots z_{c-1}$ have their prescribed typed arcs in $R$ and $c$ distinct
physical edges each, and every $z_i$ has
its prescribed spoke at $w$. The type-$j$ spokes $vw,v'w$ may be absent, and no
separation between $v$ and $v'$ is imposed.

\begin{lemma}
\label{lem:local:marked-hub-absorbers}
Let $c\ge8$ be an integer and let $\beta>0$. There exists $a>0$ such that for every integer $b\ge0$ there is $n_0\in\mathbb N$ for which the following holds for $n\ge n_0$.

Let $V,U$ be disjoint sets and let $\pi$ be a permutation of $V$.
Let $\mathcal Q=(R^0,R^K,H^0,H^K)$ be a physically injective typed extended graph on $(V,U,\pi)$, with $|V|=n$, and let $w\in U$.
Let $Y:=N_{H^K}(w)$ and $O:=N_{H^0}(w)$.
Let $\mathcal C(w)$ and $\mathcal F_j(v,v';w)$ be the one-hub cycle and tuple
families at $w$ defined at the beginning of this section, with separation distance $b$.

Suppose $|\mathcal C(w)|\ge\beta n^c$, $|\mathcal F_K(v,v';w)|\ge\beta n^{c-1}$ for all $v\ne v'\in Y$, and
$|\mathcal F_0(v,v';w)|\ge\beta n^{c-1}$ for all $v\ne v'\in O$.
Then $|\mathcal A_{\mathcal C(w)}(X)|\ge an^{c^2}$ for every
$X\subseteq Y\cup O$ with $|X\cap Y|=1$ and $|X\cap O|=c-1$,
where $\mathcal A_{\mathcal C(w)}(X)$ is the paired-absorber
family in \eqref{eq:paired-absorbers:two-classes}, with classes $(Y,O)$.
\end{lemma}
\begin{proof}
Set $a:=(\beta/2)^{c+1}$ and $n_0:=\lceil2c\cdot c!/\beta\rceil$, and let $n\ge n_0$.
Physical injectivity allows at most one arc of each type with given tail and head, so
each $c$-set supports at most $c!$ members of $\mathcal C(w)$.
The absorbers below exchange each root with a vertex of a new cycle along a
common path. Fix $X\in\mathcal R_{c-1}(Y,O)$ and order it as
$x_0,\ldots,x_{c-1}$, with $x_0\in Y$ and $x_i\in O$ for $i>0$.
At most $cn^{c-1}$ sets of size $c$ meet $X$, so at most
$c\cdot c!\,n^{c-1}\le\beta n^c/2$ cycles of $\mathcal C(w)$ meet $X$, and at
least $\beta n^c/2$ cycles $C_*\in\mathcal C(w)$ avoid $X$. For each
$C_*$, let $y_0:=y_{C_*}$ and order its other vertices as $y_1,\ldots,y_{c-1}$
in a fixed way.

For $i=0$ we choose a tuple in $\mathcal F_K(x_i,y_i;w)$, and for $i>0$ a
tuple in $\mathcal F_0(x_i,y_i;w)$, avoiding $X\cup V(C_*)$ and the
vertices of the earlier tuples, at most $2c+(c-1)^2=c^2+1$ vertices. A
specified forbidden vertex fixes one of the $c-1$ positions, so these exclusions
remove at most $(c-1)(c^2+1)n^{c-2}\le c\cdot c!\,n^{c-2}\le\beta n^{c-1}/2$
tuples, and each choice has at least $\beta n^{c-1}/2$ possibilities. The two cycles obtained by
adjoining $x_i$ and $y_i$ belong to $\mathcal C(w)$: the tuple supplies their
typed arcs, their separation and physical conditions and the spokes at its
entries. The spokes $x_iw$ and $y_iw$ have the types these cycles require at
$x_i$ and $y_i$: type $K$ for $i=0$, as $x_0,y_0\in Y$, and type $0$ for $i>0$,
as $x_i,y_i\in O$. With $C_*$, these cycles give a member of
$\mathcal A_{\mathcal C(w)}(X)$ by \eqref{eq:paired-absorbers:two-classes}. The
ordered vertices and the chosen members of $\mathcal C(w)$ recover every choice.
Thus $|\mathcal A_{\mathcal C(w)}(X)|\ge(\beta/2)^{c+1}n^{c^2}=an^{c^2}$.
\end{proof}

\Needspace{8\baselineskip}
\begin{lemma}
\label{lem:completion:marked-hub-factor}
Let $c\ge8$ be an integer, and let $\beta>0$ and $B_{\omega}>1$. There exists $\eta_*>0$ such that for every fixed separation
distance $b\in\mathbb Z_{\ge1}$ there is $n_0\in\mathbb N$ for which the following holds
for $n\ge n_0$. Let $V,U$ be disjoint sets with $|V|=n$, let
$\pi$ be a permutation of $V$, and let
$\mathcal Q=(R^0,R^K,H^0,H^K)$ be a physically injective typed
extended graph on $(V,U,\pi)$.

Let $w\in U$, $Y:=N_{H^K}(w)$ and $O:=N_{H^0}(w)$.
Let $\mathcal C(w)$ and $\mathcal F_j(v,v';w)$ be the one-hub cycle and tuple
families at $w$ defined at the beginning of this section, with separation distance $b$.
Assume $|Y|,|O|\ge\beta n$, $|\mathcal C(w)|\ge\beta n^c$, and
\begin{equation*}
 |\mathcal F_K(v,v';w)|\ge\beta n^{c-1}\quad(v\ne v'\in Y),\qquad
 |\mathcal F_0(v,v';w)|\ge\beta n^{c-1}\quad(v\ne v'\in O),
\end{equation*}
and
\begin{equation*}
 |O|=(c-1)|Y|,\qquad O\cap\pi(Y)=\varnothing.
\end{equation*}

Let $\phi:\mathcal C(w)\to\mathbb R_{\ge0}$ satisfy $B_{\omega}^{-1}n^{1-c}\le\phi(C)\le B_{\omega}n^{1-c}$ for all $C \in \mathcal C(w)$
and $\sum_{C\ni v}\phi(C)=1\pm \eta_*$ for all $v \in Y \cup O$.
Then there is a family $\mathcal P\subseteq\mathcal C(w)$ with the following properties.
\begin{itemize}
    \item $Y\mathbin{\dot\cup} O=\mathop{\dot\bigcup}_{C\in\mathcal P}V(C)$.
    
    \item The wheels $\{W(C,w):C\in\mathcal P\}$ cover every spoke at $w$ once, and their physical rim edges are distinct.

    \item The graph $G_w:=(V,\bigcup_{C\in\mathcal P}E_{\rm phys}(C))$ satisfies $\Delta(G_w)\le2$.
\end{itemize}
\end{lemma}
\begin{proof}
We may assume $\beta\le1$, as $Y\subseteq V$.
Let $a$ be the constant of Lemma~\ref{lem:local:marked-hub-absorbers}.
Physical injectivity allows at most one arc of each type with given tail and
head, so each $c$-set supports at most $c!$ members of $\mathcal C(w)$. Let
$\mathcal T^{\rm all}_{(1,c-1)}$ be the finite template family of
Section~\ref{gls:all-absorber-templates}, which depends only on $c$, and let
$\eta_*$ be given by Lemma~\ref{lem:simp:profile-factor} with
$2$, $(1,c-1)$, $c!$, $\mathcal T^{\rm all}_{(1,c-1)}$, $a$ and
$B_{\omega}\beta^{1-c}$ playing the roles of $s$, $(a_1,a_2)$, $J$,
$\mathcal T$, $a$ and $B$.
For sufficiently large $n$, Lemma~\ref{lem:local:marked-hub-absorbers} and
\eqref{eq:paired-absorbers:template-bound}, with $Y$ and $O$ playing the roles of $A$ and $B_1$, show that
$\phi$ has cycle weight and absorber estimates at scale $n$ with error
$\eta_*$, coefficient bound $B_{\omega}$ and absorber coefficient $a$, for
$\mathcal T^{\rm all}_{(1,c-1)}$ with classes $Y,O$. Set $k:=|Y|$. As
$\beta n\le k\le n$, the paragraph after
Definition~\ref{def:cycle:weight-absorber-estimates} with $\beta$ playing the role
of $\lambda_0$ gives these estimates at scale $k$ with coefficient bound
$B_{\omega}\beta^{1-c}$. Moreover $|O|=(c-1)k$, and $k\ge\beta n$ is at least
the threshold of Lemma~\ref{lem:simp:profile-factor} for sufficiently large $n$. So
Lemma~\ref{lem:simp:profile-factor} at scale $k$, with classes $Y,O$ and
weighting $\phi$, gives a factor $\mathcal P\subseteq\mathcal C(w)$.

The cycles in $\mathcal P$ are vertex-disjoint, so their arcs are distinct, and
so are their physical rim edges, by physical injectivity of $\mathcal Q$. Each vertex
of $O$ is incident with one incoming unmarked arc and one outgoing arc,
and each vertex of $Y$ with one outgoing unmarked arc and one incoming
marked arc. For a marked arc $x\to y$ entering $y\in Y$, the corresponding
edge of $G_w$ is $\{x,\pi(y)\}$. Consequently,
$d_{G_w}(z)=2\mathbf1_{z\in O}+\mathbf1_{z\in Y} +\mathbf1_{z\in\pi(Y)}\le2$ for
all $z\in V$, since $O\cap Y=\varnothing$ (as $H^0\mathbin{\dot\cup} H^K$ is simple),
$O\cap\pi(Y)=\varnothing$ and $\pi$ is a bijection.
\end{proof}

\section{Pairing the rim arcs at a prescribed vertex}
At a rim vertex $x$, each spoke $xu$ of a marked wheel is completed by an
incoming arc $z\to x$, an outgoing arc $x\to y$ and a path from $y$ to $z$ in the
spoke neighborhood of $u$. Lemma~\ref{lem:four:typed-pairing} pairs the incoming
and the outgoing arcs at $x$ with the spokes at $x$ so that the types fit, the
spokes from $z$ and $y$ to $u$ exist with the required types, and $z,y$ are far
apart in $\pi$. Lemma~\ref{lem:completion:marked-cover-down} uses it at rim
vertices. Marked $c$-wheel-divisibility does not alone
ensure such a pairing. For example, let $c\ge4$, let $R^K$ be a directed
triangle, let $R^0$ be a disjoint directed cycle of length $3(c-1)$, and let
$U:=\{u\}$, with type-$K$ spokes from $u$ to $V(R^K)$ and type-$0$ spokes to
$V(R^0)$. All four balance differences vanish, but at a triangle vertex both rim
arcs have type $K$, so no marked $c$-wheel contains them both.
Lemma~\ref{lem:four:typed-pairing} therefore requires an upper bound on the
combined number of incoming and outgoing marked arc indices at the vertex, and
degree and cut bounds on five bipartite graphs.

\begin{definition}[Marked endpoint assignment graphs]\label{gls:marked-endpoint-assignment-graphs}
\label{def:endpoints:assignment-graphs}
Let\phantomsection\label{gls:marked-endpoint-assignment-graphs:potential-rims} $V,U$ be disjoint finite sets, let $P$ be a simple graph on $V$,
let $\pi$ be a permutation of $V$, and let $d\ge0$.
We define the potential arc sets by
\begin{equation}
\begin{aligned}
 E(\overline R^0)&:=\{v\to w:vw\in E(P),\ \operatorname{dist}_\pi(v,w)>3d\},\\
 E(\overline R^K)&:=\{v\to w:v\pi(w)\in E(P),\ \operatorname{dist}_\pi(v,w)>3d\}.
\end{aligned}
\label{eq:endpoints:potential-rims}
\end{equation}
An arc $v\to w$ of type $K$ has auxiliary head $w$ and physical
edge $\{v,\pi(w)\}$. Let
$\mathcal Q=(R^0,R^K,H^0,H^K)$ have $R^j\subseteq\overline R^j$
and spoke graphs $H^j$ on $(V,U)$.
Let $A\subseteq V$ with $\pi(A)=A$, $B\subseteq U$, and $x\in V$.
For $j\in\{0,K\}$ let
\begin{equation*}
\begin{aligned}
 \overline A_j(x)&:=\{v\to x\in E(\overline R^j):v\in A\},&
 A_j(x)&:=\overline A_j(x)\cap E(R^j),\\
 \overline X_j(x)&:=\{x\to v\in E(\overline R^j):v\in A\},&
 X_j(x)&:=\overline X_j(x)\cap E(R^j),\\
 Y_j(x)&:=\{u\in B:xu\in E(H^j)\}.&&
\end{aligned}
\end{equation*}
The sets $P_{x,i}$ consist of arcs, and
$\overline P_{x,i}$ are the corresponding sets of potential arcs.
The table specifies the parts $P_{x,i},Q_{x,i}$ for each $i\in[5]$.
For target spoke densities $s,t\in[0,1]$, the last two columns give
the density $r_i$ of the required spoke type at $x$ and the density $z_i$ of the required type at the other auxiliary endpoint.
\begin{equation}
\begin{array}{c|c|c|c|c|c}
 i&P_{x,i}&Q_{x,i}&\overline P_{x,i}&r_i&z_i\\\hline
 1&A_K(x)&Y_K(x)&\overline A_K(x)&t&s\\
 2&A_0(x)&Y_0(x)&\overline A_0(x)&s&s\\
 3&X_K(x)&Y_0(x)&\overline X_K(x)&s&t\\
 4&X_0(x)&Y_0(x)&\overline X_0(x)&s&s\\
 5&X_0(x)&Y_K(x)&\overline X_0(x)&t&s
\end{array}
\label{eq:endpoints:index-table}
\end{equation}
Define $\ell_{x,i}:\overline P_{x,i}\to A$ by
$\ell_{x,i}(v\to x):=v$ for $i=1,2$ and
$\ell_{x,i}(x\to v):=v$ for $i=3,4,5$.
The same notation denotes its restriction to $P_{x,i}$. The required spoke type at the other auxiliary
endpoint is $\tau_i$, where $\tau_3:=K$ and $\tau_i:=0$ for $i\ne3$.
The\phantomsection\label{gls:marked-endpoint-assignment-graphs:potential} potential bipartite graph $\overline D_{x,i}$ has parts
$(\overline P_{x,i},B)$, with
\begin{equation*}
a'u\in E(\overline D_{x,i})\quad\Longleftrightarrow\quad
 \ell_{x,i}(a')u\in E(H^{\tau_i})
 \quad(a'\in\overline P_{x,i},\ u\in B).
\end{equation*}
The \emph{marked endpoint assignment graph} is
$D_{x,i}:=\overline D_{x,i}[P_{x,i},Q_{x,i}]$.
For\phantomsection\label{gls:marked-endpoint-assignment-graphs:neighborhoods} $a'\in\overline P_{x,i}$ and $u\in B$, define
\begin{equation}
\mathcal N_{x,i}(a'):=N_{\overline D_{x,i}}(a')\cap Q_{x,i} \quad (a'\in\overline P_{x,i}),\qquad \mathcal
M_{x,i}(u):=N_{\overline D_{x,i}}(u)\cap P_{x,i} \quad (u\in B).
\label{eq:endpoints:enlarged-neighbourhoods}
\end{equation}
For $a'\in\overline P_{x,i}$ let
\begin{equation*}
\mathcal E_{x,i}(a'):=\{a''\in\overline P_{x,i}\setminus\{a'\}:
       \operatorname{dist}_\pi(\ell_{x,i}(a'),\ell_{x,i}(a''))\le3d\}.
\end{equation*}
\end{definition}

\begin{figure}[htbp]
\centering
\begin{tikzpicture}[x=1cm,y=1cm,font=\small,>=stealth,
 part/.style={draw,rounded corners=2pt,fill=white,minimum width=1.6cm,
              minimum height=.65cm},
 incoming/.style={blue!65!black,thick},
 outgoing/.style={green!35!black,thick},
 tag/.style={fill=white,inner sep=1.5pt,font=\scriptsize},
 hub/.style={rectangle,fill=black,inner sep=1.8pt}]
\node at (2.15,3.25) {(a) Incoming assignments};
\node at (9.35,3.25) {(b) Outgoing assignments};
\node[font=\scriptsize,align=center] at (.45,2.5) {Incoming\\arcs};
\node[font=\scriptsize] at (3.85,2.5) {Hubs};
\node[font=\scriptsize,align=center] at (7.65,2.5) {Outgoing\\arcs};
\node[font=\scriptsize] at (11.05,2.5) {Hubs};
\node[part] (AK) at (.45,1.5) {$A_K(x)$};
\node[part] (A0) at (.45,0) {$A_0(x)$};
\node[part] (YKleft) at (3.85,1.5) {$Y_K(x)$};
\node[part] (Y0left) at (3.85,0) {$Y_0(x)$};
\draw[incoming] (AK.east)--node[tag,above=2pt] {$D_{x,1}$} (YKleft.west);
\draw[incoming] (A0.east)--node[tag,above=2pt] {$D_{x,2}$} (Y0left.west);
\node[part] (XK) at (7.65,1.5) {$X_K(x)$};
\node[part] (X0) at (7.65,0) {$X_0(x)$};
\node[part] (YKright) at (11.05,1.5) {$Y_K(x)$};
\node[part] (Y0right) at (11.05,0) {$Y_0(x)$};
\draw[outgoing] (XK.east)--node[tag,pos=.25,above=2pt] {$D_{x,3}$} (Y0right.west);
\draw[outgoing] (X0.east)--node[tag,below=2pt] {$D_{x,4}$} (Y0right.west);
\draw[outgoing] (X0.east)--node[tag,pos=.75,above=2pt] {$D_{x,5}$} (YKright.west);

\node at (5.75,-1.05) {(c) Two arcs assigned to the same hub};
\node[part] (in) at (3.2,-1.95) {$(z\to x,j_-)$};
\node[part] (out) at (3.2,-3.05) {$(x\to y,j_+)$};
\node[font=\scriptsize,anchor=east] at (2.05,-1.95) {Incoming};
\node[font=\scriptsize,anchor=east] at (2.05,-3.05) {Outgoing};
\node[hub,label=above:$u$] (u) at (8.4,-2.5) {};
\draw[incoming,->] (in.east)--(u);
\draw[outgoing,->] (out.east)--(u);
\node[font=\scriptsize,anchor=west] at (8.65,-2.5) {Spoke $(xu,j_-)$};
\node[font=\scriptsize] at (5.75,-3.7)
 {$ (j_-,j_+)\in\{(0,0),(0,K),(K,0)\}$};
\end{tikzpicture}
\caption{The two parts of each of the five endpoint assignment graphs.
An incoming and an outgoing arc assigned to the same hub
determine the two rim arcs paired with its spoke at $x$.}
\label{fig:endpoints:five-assignment-graphs}
\end{figure}
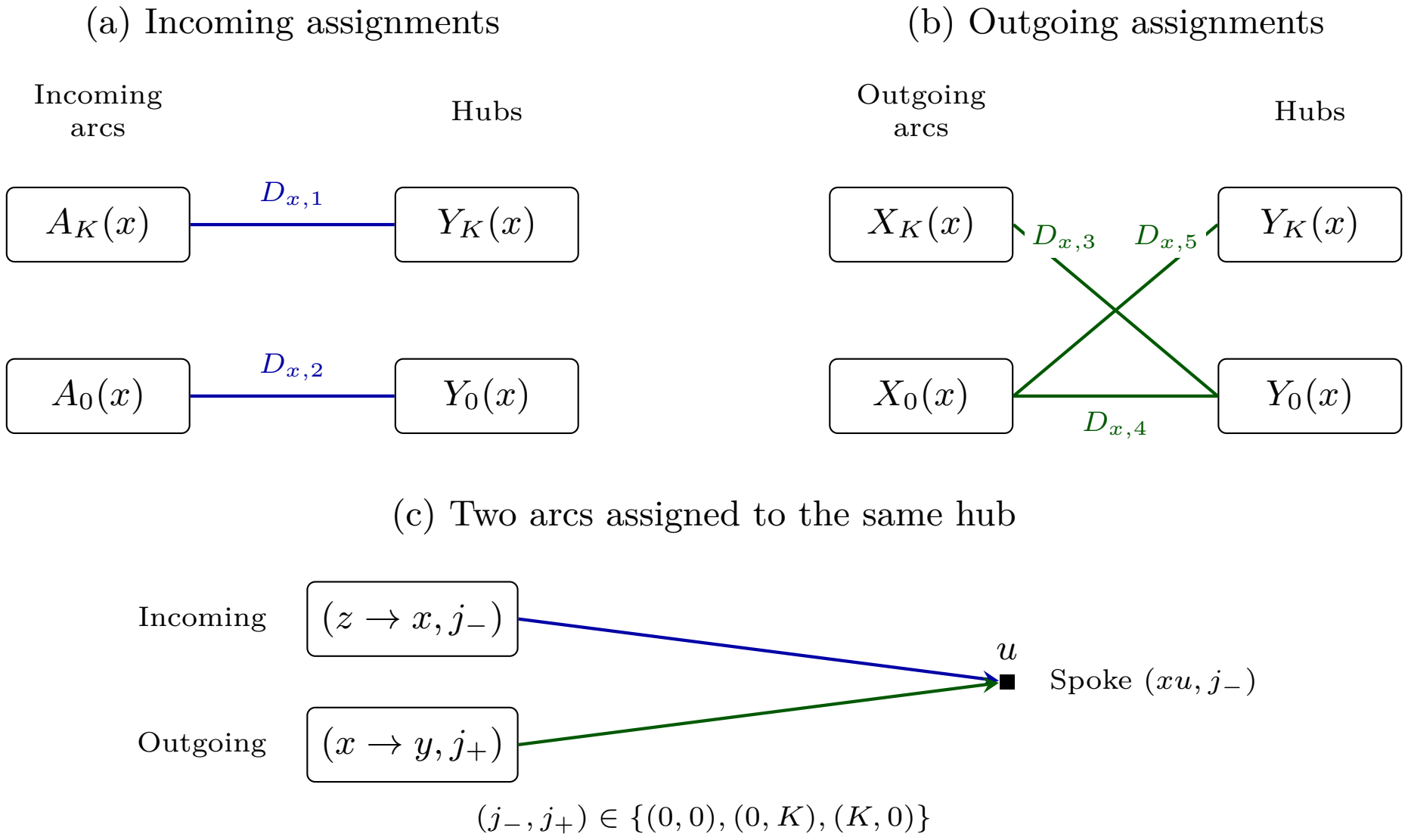

In Definition~\ref{def:endpoints:assignment-graphs}, for $d\ge2$ the arcs of
$\overline R^0$ and $\overline R^K$ are the type-$0$ and the type-$K$ arcs of the set
$\mathfrak E^{\rm mark}$ of Definition~\ref{def:completion:marked-host}.
Rows 4 and 5 of \eqref{eq:endpoints:index-table} use the same set $X_0(x)$ of outgoing type-$0$ arcs,
paired with $Y_0(x)$ and $Y_K(x)$, respectively.
Within each row the auxiliary endpoint opposite $x$ determines the arc.
Arcs of different types or directions may have the same opposite endpoint.
For $i=1,2$, an assignment of an arc $v\to x$ to a hub $u$ requires
$vu\in E(H^0)$. For $i=3$, an assignment of an arc $x\to v$
requires $vu\in E(H^K)$, whereas for $i=4,5$ it requires $vu\in E(H^0)$.
In each case the type of $xu$ is specified by $Q_{x,i}$.
For $a'\in P_{x,i}$ and $u\in Q_{x,i}$, the sets in \eqref{eq:endpoints:enlarged-neighbourhoods} are $N_{D_{x,i}}(a')$ and
$N_{D_{x,i}}(u)$, respectively. The first formula also applies to potential arcs outside $P_{x,i}$.
The second applies to every $u\in B$, even if $xu$ is absent from both spoke graphs.
Figure~\ref{fig:endpoints:five-assignment-graphs} shows the five pairs
of parts and how the two assignments at a hub specify its paired rim arcs.

The map $\ell_{x,i}$ is injective, and a $\pi$-distance ball of
radius $3d$ has at most $6d+1$ vertices. Hence
\begin{equation}
 |\mathcal E_{x,i}(a')|\le6d+1
 \quad(x\in V,\ i\in[5],\ a'\in\overline P_{x,i}).
 \label{eq:endpoints:exceptional-bound}
\end{equation}

\Needspace{4\baselineskip}
\begin{lemma}
\label{lem:pairing:degree-cut-hall}
Let $X,Y$ be disjoint finite sets with $|X|=|Y|$, let $s>0$ and
$0<\epsilon<\lambda$, and let $B$ be a bipartite graph on $(X,Y)$.
Suppose every vertex has degree at least $\lambda s$, and
$e_B(P,Q)>0$ whenever $P\subseteq X$, $Q\subseteq Y$ and
$|P|,|Q|\ge\epsilon s$. Then $B\text{ has a perfect matching}$. \end{lemma}
\begin{proof}
Suppose Hall's condition fails at $S\subseteq X$.
Then $S\ne\varnothing$ and $T:=Y\setminus \Gamma_B(S)\ne\varnothing$.
If $|S|<\lambda s$, a vertex of $S$ has at least $\lambda s$
neighbors, contradicting $|\Gamma_B(S)|<|S|$.
If $|T|<\lambda s$, every vertex of $T$ has all its neighbors in
$X\setminus S$, whose size is less than $|T|$, again a contradiction.
Otherwise $|S|,|T|\ge\lambda s>\epsilon s$, contrary to
$e_B(S,T)=0$. Hall's theorem (Theorem~\ref{thm:prelim:hall})
therefore gives a perfect matching.
\end{proof}

\Needspace{7\baselineskip}
\begin{lemma}
\label{lem:four:typed-pairing}
Let $b,M\ge1$ be integers, let $\kappa,\lambda>0$, and let
$0<2\epsilon<\min\{\kappa,\lambda\}$.
There is $s_0\in\mathbb N$ such that the following holds for
integers $s\ge s_0$.
Let $A=A_K\mathbin{\dot\cup} A_0$, $X=X_K\mathbin{\dot\cup} X_0$ and
$Y=Y_K\mathbin{\dot\cup} Y_0$ be finite index sets of size $s$, with
$|A_K|=|Y_K|=k$, $|X_K|=l$ and $k+l\le(1-\kappa)s$. The three index sets are taken as disjoint copies.
Let $\pi$ be a permutation of a finite set $V$, and let
$\ell_A:A\to V$, $\ell_X:X\to V$ satisfy
$|\ell_A^{-1}(v)|,|\ell_X^{-1}(v)|\le M$ for $v\in V$.
Let $B_1,\ldots,B_5$ be bipartite graphs on the ordered pairs
$(A_K,Y_K)$, $(A_0,Y_0)$, $(X_K,Y_0)$, $(X_0,Y_0)$ and $(X_0,Y_K)$, respectively. For each graph $B_i$
on $(P_i,Q_i)$ suppose that
\begin{equation*}
 d_{B_i}(z)\ge2\lambda s\quad(z\in P_i\cup Q_i),\qquad
 e_{B_i}(P,Q)\ge\lambda|P||Q|
 \quad(P\subseteq P_i,\ Q\subseteq Q_i,\ |P|,|Q|\ge\epsilon s).
\end{equation*}
Then there exist bijections $f:A\to Y$ and $g:X\to Y$ such that
\begin{equation*}
\begin{gathered}
 (a,f(a))\in E(B_1)\cup E(B_2)\quad(a\in A),\qquad
 (x,g(x))\in E(B_3)\cup E(B_4)\cup E(B_5)\quad(x\in X),\\
 f(A_K)=Y_K,\qquad g(X_K)\subseteq Y_0,\qquad \operatorname{dist}_\pi\bigl(\ell_A(f^{-1}(y)), \ell_X(g^{-1}(y))\bigr)>b\quad(y\in Y).
\end{gathered}
\end{equation*}
\end{lemma}
\begin{proof}
Set $N_b:=M(2b+1)$ and $s_0:=1+\lfloor N_b/(\lambda\min\{1,\epsilon\})\rfloor$,
so that $N_b\le\lambda s$ and $N_b<\lambda\epsilon s$ for $s\ge s_0$. The graphs $B_1,B_2$ have balanced parts and
satisfy the assumed degree and cut bounds, so
Lemma~\ref{lem:pairing:degree-cut-hall} gives a perfect matching in each, and
their union defines $f$. For $i=3,4,5$, let
\begin{equation*}
 E(\widetilde B_i):=\{xy\in E(B_i):
 \operatorname{dist}_\pi(\ell_X(x),\ell_A(f^{-1}(y)))>b\}.
\end{equation*}
At each $y$ at most $N_b$ edges are removed, since a ball of $\pi$-distance
radius $b$ contains at most $2b+1$ vertices of $V$, each with at most $M$
preimages under $\ell_X$. At each $x\in X$ at most $N_b$ edges are removed as
well, since at most $N_b$ indices $a\in A$ have $\operatorname{dist}_\pi(\ell_X(x),\ell_A(a))\le b$,
and $f$ sends them to distinct vertices of $Y$. So each $\widetilde B_i$ has
minimum degree at least $\lambda s$. For $P\subseteq P_i$ and $Q\subseteq Q_i$
with $|P|,|Q|\ge\epsilon s$, we have
$e_{\widetilde B_i}(P,Q)\ge\lambda|P||Q|-N_b\min\{|P|,|Q|\}>0$, since
$\lambda\epsilon s>N_b$.

Let $B^+:=\widetilde B_3\cup\widetilde B_4\cup\widetilde B_5$ on $(X,Y)$.
Each vertex of $X\cup Y$ lies in a part of one of these graphs, so it has at
least $\lambda s$ neighbors in $B^+$. Suppose Hall's condition fails at
$S\subseteq X$, and let $T:=Y\setminus\Gamma_{B^+}(S)$. Then $|S|+|T|>s$, and
no $\widetilde B_i$ has an edge between $S$ and $T$. A vertex of $S$ has its
neighbors in $\Gamma_{B^+}(S)$, and a vertex of $T$ has its neighbors in
$X\setminus S$, so $|S|>|\Gamma_{B^+}(S)|\ge\lambda s$ and
$|T|>s-|S|\ge\lambda s$. As $\lambda>2\epsilon$, both exceed $2\epsilon s$. If
$|S\cap X_0|\ge\epsilon s$, then $T\cap Y_0$ or $T\cap Y_K$ has at least
$\epsilon s$ vertices, and the edge count for $\widetilde B_4$ or
$\widetilde B_5$ gives an edge between $S$ and $T$. If
$|T\cap Y_0|\ge\epsilon s$, then $S\cap X_K$ or $S\cap X_0$ has at least
$\epsilon s$ vertices, and $\widetilde B_3$ or $\widetilde B_4$ gives such an
edge. Hence $|S\cap X_0|,|T\cap Y_0|<\epsilon s$, and
$|S|+|T|<|X_K|+|Y_K|+2\epsilon s\le(1-\kappa+2\epsilon)s<s$, as
$\kappa>2\epsilon$, a contradiction. Hall's theorem
(Theorem~\ref{thm:prelim:hall}) therefore supplies a perfect matching of
$B^+$, which defines $g$. Every edge $xy$ of $B^+$ satisfies
$\operatorname{dist}_\pi(\ell_X(x),\ell_A(f^{-1}(y)))>b$, so this holds with
$x=g^{-1}(y)$ for every $y\in Y$. The parts of $B_1,B_2,\widetilde B_3$ give
$f(A_K)=Y_K$ and $g(X_K)\subseteq Y_0$.
\end{proof}

\section{Endpoint assignment graphs after random restriction}
Lemmas~\ref{lem:four:typed-pairing} and~\ref{lem:pr:ordinary-endpoints} need
degree and cut bounds on bipartite graphs between arcs or rim neighbors at a
rim vertex $x$ and hubs adjacent to $x$.
Lemma~\ref{lem:new:cuts-from-codegrees} obtains cut bounds from degree and
codegree bounds by a second-moment count. Pairs of large codegree are allowed
within a graph of bounded maximum degree, which in the applications joins pairs
close in $\pi$. Lemma~\ref{lem:four:typed-pairing} is used in
Lemma~\ref{lem:completion:marked-cover-down}, and
Lemma~\ref{lem:pr:ordinary-endpoints} is used, for $r\ge4$, in
Lemma~\ref{lem:completion:ordinary-cover-down}. There $T\subseteq I\subseteq V$,
where $V$ and $I$ are the rim vertex sets of two consecutive levels of the vortex
(Definition~\ref{gls:vortex}), and $T$ is that of the next level, or $T=\varnothing$ at the
last step. At rim
vertices in $T$, Lemma~\ref{lem:new:cuts-from-codegrees} gives these cut bounds
without sampling. At a rim vertex $x\in V\setminus I$, the random reservoirs
at $x$ chosen in the proofs of the cover-down steps give the random restriction in Theorem~\ref{thm:new:fresh-candidacy},
and the theorem gives degree and cut lower bounds there, also after at most
$\zeta s_R$ vertices in total are added to or removed from the two sampled parts and
the edges of a graph of maximum degree at most $\zeta s_R$ are deleted. Here
$s_R$ is the smaller of the two expected sample sizes rounded down, and $\zeta$
does not depend on $\rho$ or $b$. The proof of the theorem
estimates the degrees into the sample at every vertex, sampled or not, and
the codegrees of the nonexceptional pairs in the first part, so additions to
the sample do no harm.

\begin{lemma}
\label{lem:new:cuts-from-codegrees}
Let $m,n\in\mathbb Z_{\ge0}$, $p\in[0,1]$ and $\eta,b\ge0$.
Let $D$ be a bipartite graph on $(A,B)$, where $|A|=m$, $|B|=n$,
and $d_D(x)=(p\pm\eta)n$ for $x\in A$.
Suppose a graph $J$ on $A$, of maximum degree at most $b$, contains
every distinct pair $x,x'$ with
$|N_D(x)\cap N_D(x')|>(p^2+\eta)n$.
Then, for $\varnothing\ne P\subseteq A$ and $\varnothing\ne Q\subseteq B$,
\begin{equation*}
\bigl|e_D(P,Q)-p|P||Q|\bigr|
 \le |P||Q|\left(\frac{3\eta n}{|Q|}
                  +\frac{(b+1)n}{|P||Q|}\right)^{1/2}.
\end{equation*}
\end{lemma}

The proof is given in Appendix~\ref{app:proof:lem-new-cuts-from-codegrees}.

\Needspace{7\baselineskip}
\begin{theorem}
\label{thm:new:fresh-candidacy}
Let $0<p_*,a\le1$ and $\epsilon>0$.
There are $\eta_0,\zeta>0$ such that, for every integer $b\ge0$
and every $\rho\in(0,1)$, there is $N_0\in\mathbb N$ with the following property.
Let $N\ge N_0$ and $p\in[p_*,1]$. Let $D$ be a bipartite graph
with parts $A,B$ of sizes $m,n$, respectively, where $m,n\in[aN,N]$.
Suppose
\begin{equation*}
 d_D(x)=(p\pm\eta_0)n\quad(x\in A),\qquad
 d_D(y)=(p\pm\eta_0)m\quad(y\in B).
\end{equation*}
Let $J$ be the graph on $A$ in which distinct $x,x'$ are adjacent
precisely when $|N_D(x)\cap N_D(x')|>(p^2+\eta_0)n$. Assume $\Delta(J)\le b$. Let $m':=\lfloor\rho m\rfloor$, $n':=\lfloor\rho n\rfloor$ and
$s_R:=\min\{m',n'\}$. Form $A'\subseteq A$ and $B'\subseteq B$
by including each vertex of $A\cup B$ independently with probability $\rho$.
With probability at least $1-N^{-10}$, the following holds
simultaneously for every $A''\subseteq A$, $B''\subseteq B$ with
$|A''\triangle A'|+|B''\triangle B'|\le\zeta s_R$ and every $F\subseteq D[A'',B'']$ with
$\Delta(F)\le\zeta s_R$.
The graph $D'':=D[A'',B'']-F$ satisfies
\begin{enumerate}[label=\textup{(\roman*)}]
\item $d_{D''}(x)\ge(p_*/2)|B''|$ for $x\in A''$ and
$d_{D''}(y)\ge(p_*/2)|A''|$ for $y\in B''$, and
\item $e_{D''}(P,Q)\ge(p_*/2)|P||Q|$ whenever
$P\subseteq A''$, $Q\subseteq B''$, $|P|\ge\epsilon|A''|$ and
$|Q|\ge\epsilon|B''|$.
\end{enumerate}
\end{theorem}

The proof is given in Appendix~\ref{app:proof:thm-new-fresh-candidacy}.

\Needspace{6\baselineskip}
\subsection{Estimates for marked endpoint assignment graphs}
For the five marked endpoint assignment graphs,
Lemma~\ref{lem:new:marked-endpoint-counts} brings the neighborhood estimates
\eqref{eq:endpoints:marked-input} into the form
\eqref{eq:endpoints:marked-counts} required by
Lemma~\ref{lem:new:cuts-from-codegrees} and
Theorem~\ref{thm:new:fresh-candidacy}. If its error $e$ is at most $e_0$, it
also bounds their parts from below, and by \eqref{eq:endpoints:marked-ratio}
the marked arcs between $x$ and $A$ number at most $3/c$ times the spokes from
$x$ to $B$. As $c\ge8$, this leaves room in the bound required by
Lemma~\ref{lem:four:typed-pairing}.

\begin{lemma}
\label{lem:new:marked-endpoint-counts}
Let $\kappa,p_*>0$ and let $c\ge8$ be an integer.
There are $C,a_0,e_0>0$ such that the following holds for every
$d\ge0$ and $\varepsilon,\delta\ge0$.
Let $V,U$ be disjoint, let $P$ be a simple graph on $V$, and let
$\pi$ be a permutation of $V$.
Let $A\subseteq V$, $B\subseteq U$ satisfy
$a=|A|>0$, $\kappa a\le b=|B|\le a$ and $\pi(A)=A$.
Suppose
\begin{equation*}
\begin{gathered}
 p,p_K,s,t\in[p_*,1],\quad p=(c-1)p_K,\quad s=(c-1)t,\\
 p_KD_A=tb,\quad a/2\le D_A\le2a,\quad
 d_P(v;A)=D_A\pm \delta a\quad(v\in V).
\end{gathered}
\end{equation*}
Let $\mathcal Q=(R^0,R^K,H^0,H^K)$ be physically injective, with
$R^j\subseteq\overline R^j$ for $j\in\{0,K\}$. Recall from
\eqref{eq:endpoints:potential-rims} that $x\to y$ belongs to
$\overline R^j$ exactly when $\operatorname{dist}_\pi(x,y)>3d$ and
its physical edge ($xy$ for $j=0$, $x\pi(y)$ for $j=K$) lies in $P$.
For $x\in V$ and $i\in[5]$, take the parts $P_{x,i},Q_{x,i}$, the potential
arc set $\overline P_{x,i}$ and the spoke densities $r_i,z_i$ from row $i$
of \eqref{eq:endpoints:index-table}, using $s,t$ as above. Let
$\mathcal N_{x,i},\mathcal M_{x,i}$ be defined by
\eqref{eq:endpoints:enlarged-neighbourhoods}. For $a'\in\overline P_{x,i}$,
$\mathcal E_{x,i}(a')$ consists of the other arcs in
$\overline P_{x,i}$ whose auxiliary endpoint opposite $x$ is at
$\pi$-distance at most $3d$ from that of $a'$
(Definition~\ref{def:endpoints:assignment-graphs}).

Let $q_1:=q_3:=p_K$, $q_2:=q_4:=q_5:=p$ and
$m_{x,i}:=|\overline P_{x,i}|$. For every $x\in V$ and $i\in[5]$,
assume
\begin{equation}
\begin{aligned}
 |P_{x,i}|&=q_i m_{x,i}\pm\varepsilon a,&
 |Q_{x,i}|&=r_i b\pm\varepsilon b,\\
 |\mathcal N_{x,i}(a')|&=r_i z_i b\pm\varepsilon b &&(a'\in\overline P_{x,i}),\\
 |\mathcal M_{x,i}(u)|&=z_i q_i m_{x,i}\pm\varepsilon a &&(u\in B),\\
 |\mathcal N_{x,i}(a')\cap\mathcal N_{x,i}(a'')| &\le r_i z_i^2b+\varepsilon b && (a',a''\in\overline P_{x,i},\:\: a''\notin\mathcal E_{x,i}(a')\cup\{a'\}).
\end{aligned}
\label{eq:endpoints:marked-input}
\end{equation}

Let $e:=C(\varepsilon+\delta+(d+1)/a)$.
Then, for every $x\in V$ and $i\in[5]$,
\begin{equation}
\begin{aligned}
 |\mathcal N_{x,i}(a')|&=(z_i\pm e)|Q_{x,i}| &&(a'\in\overline P_{x,i}),\\
 |\mathcal M_{x,i}(u)|&=(z_i\pm e)|P_{x,i}| &&(u\in B),\\
 |\mathcal N_{x,i}(a')\cap\mathcal N_{x,i}(a'')| &\le(z_i^2+e)|Q_{x,i}| && (a',a''\in\overline P_{x,i},\:\: a''\notin\mathcal E_{x,i}(a')\cup\{a'\}).
\end{aligned}
\label{eq:endpoints:marked-counts}
\end{equation}

If $e\le e_0$, then $|P_{x,i}|,|Q_{x,i}|\ge a_0a$ and,
writing $k_x:=|A_K(x)|$, $l_x:=|X_K(x)|$ and
$s_x:=|Y_0(x)|+|Y_K(x)|$,
\begin{equation}
 k_x+l_x\le3s_x/c.
 \label{eq:endpoints:marked-ratio}
\end{equation}
\end{lemma}
\begin{proof}
If $\kappa>1$ or $p_*>1$, no $A,B$ and $p$ satisfy the hypotheses, as
$\kappa a\le b\le a$ and $p_*\le p\le1$. So we may assume $\kappa,p_*\le1$.
Set $\theta:=\varepsilon+\delta+(d+1)/a$, $L:=6d+2$,
$C:=1000(c+1)/(\kappa p_*)$, $e_0:=1/2$ and $a_0:=\kappa p_*/4$.
The definitions of $\overline P_{x,i}$ give
\begin{equation*}
 0\le d_P(\pi(x);A)-m_{x,1}\le L,\qquad
 0\le d_P(x;A)-m_{x,i}\le L\quad(i=2,3,4,5).
\end{equation*}
A marked arc $y\to x$ entering $x$ requires the edge $\{y,\pi(x)\}$ of $P$.
For outgoing marked arcs, $\pi(A)=A$ gives
$|A\cap\pi^{-1}(N_P(x))|=d_P(x;A)$.
The distance exclusion removes at most $6d+1\le L$ possible endpoints.
Thus $m_{x,i}=D_A\pm (\delta a+L)$ and
$|P_{x,i}|=q_iD_A\pm 7\theta a$. If $e=C\theta\ge1$, then
$\mathcal N_{x,i}(a')\subseteq Q_{x,i}$ for every $a'\in\overline P_{x,i}$
and $\mathcal M_{x,i}(u)\subseteq P_{x,i}$ for every $u\in B$.
Since $0\le z_i\le1$, these inclusions give the first two bounds in
\eqref{eq:endpoints:marked-counts}. The intersection in the third bound
also has size at most $|Q_{x,i}|$. We may therefore assume $e<1$.
Then $|P_{x,i}|\ge p_*a/4$ and
$|Q_{x,i}|\ge p_*b/2\ge\kappa p_*a/2$.
Using the estimates for $|\mathcal N_{x,i}(a')|$ and
$|Q_{x,i}|$ in \eqref{eq:endpoints:marked-input}, we obtain
\begin{equation*}
\bigl||\mathcal N_{x,i}(a')|-z_i|Q_{x,i}|\bigr| \le\bigl||\mathcal N_{x,i}(a')|-r_i z_i b\bigr|
+z_i\bigl||Q_{x,i}|-r_i b\bigr|\le2\varepsilon b\le(4\varepsilon/p_*)|Q_{x,i}|.
\end{equation*}
The estimates for $|\mathcal M_{x,i}(u)|$ and $|P_{x,i}|$ similarly give
\begin{equation*}
\bigl||\mathcal M_{x,i}(u)|-z_i|P_{x,i}|\bigr| \le\bigl||\mathcal M_{x,i}(u)|-z_iq_i m_{x,i}\bigr|
+z_i\bigl||P_{x,i}|-q_i m_{x,i}\bigr|\le2\varepsilon a\le(8\varepsilon/p_*)|P_{x,i}|.
\end{equation*}
For $a',a''\in\overline P_{x,i}$ with
$a''\notin\mathcal E_{x,i}(a')\cup\{a'\}$, the last inequality
of \eqref{eq:endpoints:marked-input} gives
$|\mathcal N_{x,i}(a')\cap\mathcal N_{x,i}(a'')| \le z_i^2|Q_{x,i}|+2\varepsilon b \le(z_i^2+4\varepsilon/p_*)|Q_{x,i}|$.
These inequalities prove \eqref{eq:endpoints:marked-counts}.

For $e\le e_0$, the preceding inequalities give
$|P_{x,i}|,|Q_{x,i}|\ge a_0a$.
By \eqref{eq:endpoints:index-table}, $k_x=|P_{x,1}|$, $l_x=|P_{x,3}|$ and
$s_x=|Q_{x,1}|+|Q_{x,2}|$. Using $p_KD_A=tb$ and $s+t=ct$, we obtain
$k_x+l_x\le2tb+14\theta a$ and $s_x\ge ctb-2\varepsilon b$.
By the value of $C$,
$(14c+6)\theta a\le ctb$, since $tb\ge\kappa p_*a$.
Thus $c(k_x+l_x)\le3s_x$, proving
\eqref{eq:endpoints:marked-ratio}.
\end{proof}

\section{Separated endpoint pairs and bipartite assignments}\label{sec:endpoints:pairs-and-assignments}

For ordinary $r$-wheels with $r\ge4$, the remaining rim neighbors of a rim
vertex $x$ are split into
pairs, one for each remaining spoke $xu$, joined to $u$ by spokes and not
adjacent in a graph $B_0$ of bounded maximum degree, which in
Lemma~\ref{lem:completion:ordinary-cover-down} joins the pairs close in $\pi$.
That lemma obtains the degree and cut bounds of
Lemma~\ref{lem:pr:ordinary-endpoints} from the endpoint estimates
\eqref{eq:local:ordinary-candidacy}, with
Lemma~\ref{lem:new:cuts-from-codegrees} or
Theorem~\ref{thm:new:fresh-candidacy}. The proof of
Lemma~\ref{lem:pr:ordinary-endpoints} matches the hubs to a random half of the
rim neighbors, deletes at each hub $u$ its edges to the $B_0$-neighbors of its
partner, and matches the hubs to the other half.

\paragraph{Ordinary endpoint counts.}
Let $a,b>0$, $q,s\in[0,1]$ and $\varepsilon\ge0$.
Let $A,B$ be disjoint with $|A|=a$, $|B|=b$, and let $x$ be
a vertex outside $B$. Let $P$ be a graph on $A\cup\{x\}$,
$P_{\rm el}\subseteq P$, $R\subseteq P_{\rm el}$, and
$H\subseteq(A\cup\{x\})\times B$.
Let $P_x^{\rm el}:=N_{P_{\rm el}}(x;A)$, $m_x:=|P_x^{\rm el}|$,
$S_x:=N_R(x;A)$ and $T_x:=N_H(x;B)$.
Let $F$ be a graph on $A\cup\{x\}$ with $xv\notin E(F)$ for
every $v\in P_x^{\rm el}$. The endpoint estimates are
the following five inequalities:
\begingroup\displaywidowpenalty=10000
\begin{align}
 |S_x|&=qm_x\pm\varepsilon a,& |T_x|&=sb\pm\varepsilon b,\notag\\
 |N_H(v)\cap T_x|&=s^2b\pm\varepsilon b&& (v\in P_x^{\rm el}),\notag\\
 |N_H(u)\cap S_x|&=qsm_x\pm\varepsilon a&& (u\in B),\notag\\
 |N_H(v)\cap N_H(v')\cap T_x|&\le s^3b+\varepsilon b
 &&(v\ne v'\in P_x^{\rm el},\ vv'\notin E(F)).
 \label{eq:local:ordinary-candidacy}
\end{align}\endgroup

For $v,v'\in S_x$ and $u\in T_x$, the second and third rows estimate the
degrees of $v$ and $u$ in $H[S_x,T_x]$, and for $v\ne v'$ with
$vv'\notin E(F)$ the last row bounds their codegree there.

\Needspace{8\baselineskip}
\begin{lemma}
\label{lem:pr:ordinary-endpoints}
Let $0<\lambda\le1$ and let $\varepsilon:=\lambda/16$. For every integer $b_0\ge1$ and all sufficiently large $m$, the following holds. 

Let $D$ be bipartite with parts $S,T$, where $|S|=2m$ and $|T|=m$, and let $B_0$ be a graph on $S$ with $\Delta(B_0)\le b_0$.
Suppose that $d_D(v)\ge\lambda m$ for all $v \in S$, $d_D(u)\ge2\lambda m$ for all $u \in T$, and 
\begin{equation*}
 e_D(X,Y)\ge\lambda|X||Y|
 \quad(X\subseteq S,\ Y\subseteq T,\ |X|,|Y|\ge\varepsilon m).
\end{equation*}
Then $S$ has a partition $\dot\bigcup_{u\in T}\{v_u,w_u\}$ with
$uv_u,uw_u\in E(D)$ and $v_uw_u\notin E(B_0)$ for every $u\in T$.
\end{lemma}
The proof is given in Appendix~\ref{app:proof:lem-pr-ordinary-endpoints}.

\section{Local factors and extensions in extended graphs}
\label{sec:local:wheel-factors-extensions}
This section collects local tools for Part~\ref{part:completion}. Each load
below sums the weights of the cycles or triangles through a root but omits the
indicators of the root edges, so it can be estimated and compared whether or
not they are present. When they are present, it is the actual weight sum.
Lemmas~\ref{lem:completion:ordinary-estimate-changes},
\ref{lem:completion:marked-estimate-changes}
and~\ref{lem:completion:triangle-load-changes} bound its changes.
Lemmas~\ref{lem:completion:ordinary-local-factor}
and~\ref{lem:completion:triangle-endpoint-factor} turn load estimates into cycle
weight and absorber estimates and, under their size and error conditions, into
factors, at one or two hubs and, for $r=3$, at a rim vertex. Lemma~\ref{lem:completion:ordinary-cover-down} is applied to three
nested pairs. The first two are consecutive levels of the vortex
(Definition~\ref{gls:vortex}), and the third is the next level, or the empty pair at the
last step. It uses the factors at the hubs of
the third pair and, for $r=3$, at its rim vertices, and the estimates, through
Lemma~\ref{lem:new:bernoulli-factor}, at the hubs of the first level outside the
second and, for $r=3$, at the rim vertices of the first level outside the second.
The proof of Lemma~\ref{lem:completion:ordinary-absorbers} uses
Lemma~\ref{lem:completion:ordinary-local-factor} for two hubs, for
Theorem~\ref{thm:new:ordinary-relative-absorber}.
Lemmas~\ref{lem:completion:local-extensions}
and~\ref{lem:completion:marked-local-extensions} give lower bounds on common
neighborhoods for greedy choices.

\subsection{Ordinary local cycle families}
Let\phantomsection\label{gls:ordinary-local-cycle-families-and-potential-vertex-loads} $r\ge3$ be an integer, let $A,U$ be disjoint finite sets,
let $P,F$ be graphs on $A$, let $R\subseteq P-E(F)$, and let $H$
be a bipartite graph on $(A,U)$. We write $a:=|A|$ and let
$\mathcal C_r(P;F):=\{C\in\mathcal C_r(P):V(C)\text{ is independent in }F\}$.
Given $J\subseteq U$, $j=|J|\in\{1,2\}$, let
$\mathcal C_J:=\{C\in\mathcal C_r(R[N_H(J)]):V(C)\text{ is independent in }F\}$.
For $\lambda:\mathcal C_r(P)\to\mathbb R_{>0}$, $D_A,q>0$ and
$s\in(0,1]$, the normalized coefficients and targets used below are
\begin{equation}
 \phi_J(C):=\frac{2\lambda(C)}{D_Aq^rs^{j(r-1)}},\qquad
 \ell_v:=\frac2{D_A}
 \sum_{\substack{C\ni v\\V(C)\text{ independent in }F}}\lambda(C).
 \label{eq:loads:ordinary-coefficients}
\end{equation}
For\phantomsection\label{gls:ordinary-local-cycle-families-and-potential-vertex-loads:vertex-loads} any fixed function $\phi_J:\mathcal C_r(P;F)\to\mathbb R_{\ge0}$
and each $v\in A$, the potential vertex load is
\begin{equation}
 Z_{v,J}(R,H;\phi_J):=\sum_{\substack{C\ni v\\C\in\mathcal C_r(P;F)}}
 \phi_J(C)\prod_{e\in E(C)}\ind_{\{e\in E(R)\}}
 \prod_{z\in V(C)\setminus\{v\}}\prod_{u\in J}\ind_{\{zu\in E(H)\}}.
 \label{eq:loads:ordinary-neighbourhood}
\end{equation}
We write $Z_{v,J}:=Z_{v,J}(R,H;\phi_J)$ when $R,H,\phi_J$ are fixed.
The products omit the indicators of the $j$ spokes from $v$ to $J$,
so $Z_{v,J}$ does not depend on whether these spokes are present.
For $v\in N_H(J)$, all the omitted spokes are present, so
$Z_{v,J}=\sum_{C\in\mathcal C_J:\,v\in V(C)}\phi_J(C)$.
The graphs $P,F$ and the coefficient functions remain fixed while $R,H$
vary.

\begin{lemma}
\label{lem:completion:ordinary-estimate-changes}
Let $r\ge3$ be an integer and let $B_{\omega}>0$. There is $C_{\rm stab}=C_{\rm stab}(r,B_{\omega})$ such that
the following holds.

Let $P,F$ be graphs on a nonempty set $A$, let $U$ be disjoint from $A$, and let $a:=|A|$.
For each $J\in\binom U1\cup\binom U2$, fix a function
$\phi_J:\mathcal C_r(P;F)\to[0,B_{\omega}a^{1-r}]$.
Let $\mathcal Q=(R,H)$ and
$\widetilde{\mathcal Q}=(\widetilde R,\widetilde H)$ be extended
subgraphs of $(P-E(F),A\times U)$.

Here $\Delta_*$ takes the maximum, over the vertices of $A$ and the hubs in $U$, of the total number of incident rim edges and spokes. If $t\ge0$ and $\Delta_*(\mathcal Q\triangle\widetilde{\mathcal Q})\le t$,
then the loads in \eqref{eq:loads:ordinary-neighbourhood} satisfy
$|Z_{v,J}(\widetilde R,\widetilde H;\phi_J)-Z_{v,J}(R,H;\phi_J)| \le C_{\rm stab}t/a$
for all $v \in A$ and $J\in \binom{U}{1}\cup\binom{U}{2}$.
\end{lemma}
\begin{proof}
In \eqref{eq:loads:ordinary-neighbourhood}, the roots are $v$ and the hubs
in $J$. The free vertices are the other $r-1$ vertices of $C$, listed along $C$
from the neighbor of $v$ that comes first in a fixed order of $A$, so a tuple
determines $C$ and $2r!$ is a valid multiplicity bound. There are
$r+|J|(r-1)\le3r-2$ required edges, and none joins two roots, since the
spokes from $v$ to $J$ are omitted. The cycles of $\mathcal C_r(P;F)$ through
$v$ and their coefficients do not depend on $R,H$.
We apply Lemma~\ref{lem:pr:weighted-count-change} with $r-1$, $3r-2$, $2r!$,
$B_{\omega}$ and $t$ playing the roles of $f$, $q$, $J$, $B_Z$ and $u_{\rm ch}$.
Thus $C_{\rm stab}:=K_{\rm prod}(r-1,3r-2,2r!,B_{\omega})$ suffices.
\end{proof}

Lemma~\ref{lem:completion:ordinary-local-factor} weights the $r$-cycles of
$R[N_H(J)]$ whose vertex sets are independent in $F$, where $N_H(J)$ is the common
spoke neighborhood of one or two hubs, by a fixed fractional
$C_r$-decomposition $\lambda$ of $P[A]$, normalized as in
\eqref{eq:loads:ordinary-coefficients}. Under its other hypotheses, suppose that $\Delta(F)/a$ is sufficiently small, that the loads \eqref{eq:loads:ordinary-neighbourhood} are close to their targets $\ell_v$ and that \eqref{eq:local:factor-neighbourhoods} holds. Then these weights have the
estimates of Definition~\ref{def:cycle:weight-absorber-estimates}, and if $r$
divides $|N_H(J)|$ and their error is small enough,
Lemma~\ref{lem:simp:profile-factor} partitions $N_H(J)$ into such cycles. For
$v\in A$, the $r$-cycles of $P[A]$ through $v$ have total $\lambda$-weight
$d_P(v;A)/2$, which is $(D_A\pm\delta a)/2$ by the degree hypothesis $d_P(v;A)=D_A\pm\delta a$ of Lemma~\ref{lem:completion:ordinary-local-factor}. As $\lambda(C)=O(a^{2-r})$, those whose vertex
sets contain an edge of $F$ have total weight $O(\Delta(F))$, so
$\ell_v=1\pm O(\delta+\Delta(F)/a)$ since $D_A\ge a/2$. In the proof, each absorber that we count is built from an $r$-cycle on new
vertices and, for each root, a path whose two ends are both adjacent to the
root and to its own vertex of the cycle, found in $N_H(J)$ by
\eqref{eq:local:factor-neighbourhoods}.

\Needspace{8\baselineskip}
\begin{lemma}
\label{lem:completion:ordinary-local-factor}
Let $r\ge3$, $\alpha,p_*>0$ and $B_{\lambda}>1$. There exist
$B_{\omega}>1$, $a_*,C_{\rm err},\varepsilon_0,\eta_{\rm fac}>0$ and $a_0\in\mathbb N$
such that the following holds for $0\le\varepsilon\le\varepsilon_0$.
Let $A,J$ be disjoint finite sets with $|A|=a\ge a_0$ and
$|J|=j\in\{1,2\}$. Let $\delta,\xi\ge0$, $q\in[p_*,1]$,
$s\in[p_*,1]$ and $a/2\le D_A\le2a$.

Let $P$ be a graph with $A\subseteq V(P)$ such that
$\delta(P[A])\ge(\delta_{C_r}+\alpha)a$ and
$d_P(v;A)=D_A\pm\delta a$ for every $v\in A$.

Suppose $\lambda$ is a fractional $C_r$-decomposition of
$P[A]$ with $B_{\lambda}^{-1}a^{2-r}\le\lambda(C)\le B_{\lambda}a^{2-r}$.
Let $F$ be a graph on $A$, let $P_{\rm el}:=P[A]-E(F)$, and let
$R\subseteq P_{\rm el}$. Let $H$ be a bipartite graph with parts $A,J$.
Let $\mathcal C_J$ consist of
the $r$-cycles in $R[N_H(J)]$ whose vertex sets are independent in $F$. Suppose
\begin{equation}
 |N_H(J)\cap N_R(S)|
 \ge q^{|S|}s^j|A\cap N_{P_{\rm el}}(S)|-\varepsilon a
 \quad(S\subseteq A,\ |S|\le h_r),
 \label{eq:local:factor-neighbourhoods}
\end{equation}
where $h_3:=3$ and $h_r:=2$ for $r\ge4$.
With $\phi_J$ and $\ell_v$ defined by
\eqref{eq:loads:ordinary-coefficients}, assume
$\Delta(F)\le\varepsilon_0a$ and
\begin{equation}
 Z_{v,J}(R,H;\phi_J)=\ell_v\pm \xi\qquad(v\in A).
 \label{eq:neighbourhood:root-load-error}
\end{equation}
Then the following hold.
\begin{itemize}
    \item $\phi_J|_{\mathcal C_J}$ has cycle weight and absorber estimates on $N_H(J)$ at scale $a$, with error $C_{\rm err}(\delta+\Delta(F)/a)+\xi$, coefficient bound $B_{\omega}$ and absorber coefficient $a_*$, for the ordinary template family $\mathfrak T_r$.

    \item If $r\mid|N_H(J)|$ and $C_{\rm err}(\delta+\Delta(F)/a)+\xi\le\eta_{\rm fac}$,
    then there is a subfamily $\mathcal P_J\subseteq\mathcal C_J$ whose vertex sets partition $N_H(J)$.
\end{itemize}
\end{lemma}
\begin{proof}
We may assume $p_*\le1$, as $q\in[p_*,1]$, and $\alpha<1/2$, as
$\delta_{C_r}\ge1/2$ by Proposition~\ref{prop:four:lower} and $\delta(P[A])<a$.
Proposition~\ref{prop:four:lower} also gives $\delta_{C_3}\ge3/4$.
Set $B_{\omega}:=4B_{\lambda}p_*^{2-3r}$, so that $B_{\omega}>1$, and set
$C_{\rm err}:=4r!B_{\lambda}$, $\gamma:=\alpha p_*^5$, $a_*:=\gamma^{r^2}$ and
$\kappa_0:=p_*^2/(2r)$. Let $\eta_*$ and $k_0$ be the constants of
Lemma~\ref{lem:simp:profile-factor} with $1$, $(r)$, $r!$, $\mathfrak T_r$, $a_*$
and $B_{\omega}\kappa_0^{1-r}$ playing the roles of $s$, $(a_1,\ldots,a_s)$, $J$,
$\mathcal T$, $a$ and $B$. Set $\eta_{\rm fac}:=\eta_*$,
$\varepsilon_0:=\gamma/(4r(r+1))$ and
$a_0:=\lceil\max\{k_0/\kappa_0,4r(r+1)/\gamma\}\rceil$.
The coefficient bounds follow from \eqref{eq:loads:ordinary-coefficients},
$a/2\le D_A\le2a$ and $q,s\in[p_*,1]$.
Since $\lambda$ has load one on every edge of $P[A]$,
$\sum_{C\ni v}\lambda(C)=d_P(v;A)/2$.
There are at most $\Delta(F)$ edges of $F$ incident with $v$
and at most $a\Delta(F)/2$ other edges of $F$. Counting the cycles
through $v$ that contain the endpoints of one of these edges gives
\begin{equation*}
 \bigl|\{C\in\mathcal C_r(P[A]):v\in V(C),\
                 E(F[V(C)])\ne\varnothing\}\bigr|
 \le r!\,\Delta(F)a^{r-2}.
\end{equation*}
Indeed, fixing such an edge leaves at most $r-2$ free vertices if
it contains $v$, and at most $r-3$ otherwise, so at most $(r-1)!a^{r-2}$ or
$(r-1)!a^{r-3}$ of these cycles, respectively, contain its endpoints, and
$(r-1)!\bigl(\Delta(F)a^{r-2}+(a\Delta(F)/2)a^{r-3}\bigr)\le r!\,\Delta(F)a^{r-2}$.
Multiplying by
$\lambda(C)\le B_{\lambda}a^{2-r}$ bounds the removed weight by
$r!B_{\lambda}\Delta(F)$.
As $|d_P(v;A)/D_A-1|\le2\delta$ and $D_A\ge a/2$, it follows that
$\ell_v=1\pm C_{\rm err}(\delta+\Delta(F)/a)$.
For $v\in N_H(J)$, the identity after \eqref{eq:loads:ordinary-neighbourhood}
and \eqref{eq:neighbourhood:root-load-error} give
\begin{equation*}
 \left|\sum_{C'\in\mathcal C_J:v\in V(C')}\phi_J(C')-1\right|
 =|Z_{v,J}-1|\le |Z_{v,J}-\ell_v|+|\ell_v-1|
 \le\xi+C_{\rm err}(\delta+\Delta(F)/a).
\end{equation*}
Taking $S=\varnothing$ in \eqref{eq:local:factor-neighbourhoods}
gives $|N_H(J)|\ge(s^j-\varepsilon)a$.

We prove the absorber bounds by successive choices in $R$ and $H$. Every
chosen free vertex is outside the roots, all previously chosen vertices, and
their neighbors in $F$. This excludes at most
$(r^2+r)(1+\Delta(F))\le\gamma a/2$ vertices at each step, by the values of
$\varepsilon_0$ and $a_0$. Each choice below is made in a set containing
$N_H(J)\cap N_R(S)$ for some $S\subseteq A$ with $|S|\le h_r$. Since
$\delta(P[A])\ge(1/2+\alpha)a$, and $\delta(P[A])\ge(3/4+\alpha)a$ if $r=3$,
the set $A\cap N_P(S)$ has at least $a$, $(1/2+\alpha)a$, $2\alpha a$ and
$(1/4+3\alpha)a$ vertices for $|S|=0,1,2,3$, respectively, the last only for
$r=3$, and passing from
$P$ to $P_{\rm el}$ removes at most $|S|\Delta(F)$ of them. As $q,s\ge p_*$,
$j\le2$ and $\alpha<1/2$, \eqref{eq:local:factor-neighbourhoods} therefore
gives $|N_H(J)\cap N_R(S)|\ge(2\gamma-4\varepsilon_0)a$, so at least $\gamma a$
choices remain at each step.
We choose distinct vertices $y_1,\ldots,y_r$ in order so that
$y_1\cdots y_ry_1$ is a cycle in $R[N_H(J)]$.
After choosing $y_1\in N_H(J)$, we choose $y_i\in N_H(J)\cap N_R(y_{i-1})$
for $2\le i<r$, and then
$y_r\in N_H(J)\cap N_R(y_{r-1})\cap N_R(y_1)$.

We pair the prescribed roots with $y_1,\ldots,y_r$. For each pair $z,y$,
we seek a path on $r-1$ vertices of $N_H(J)$ whose endpoints are adjacent in
$R$ to both $z$ and $y$. Closing the path at $z$ or at $y$ gives the two
required cycles. For $r\ge4$, we choose its two endpoints in $N_R(z)\cap N_R(y)\cap N_H(J)$.
The path uses $r-3$ internal vertices. We choose them successively
as neighbors of the preceding vertex, with the last also adjacent to
the other endpoint. For $r=4$, this is the only internal vertex.
For $r\ge4$, each choice requires adjacency in $R$ to at most two
specified vertices.
For $r=3$, we choose $z_1\in N_R(z)\cap N_R(y)\cap N_H(J)$ and then
$z_2\in N_H(J)\cap N_R(z)\cap N_R(y)\cap N_R(z_1)$.
The construction never requires two distinct prescribed roots to lie in the same constituent cycle. The prescribed roots need not form an independent set in $F$.

The vertices $y_1,\ldots,y_r$ and the $r$ paths use $r+r(r-1)=r^2$
free vertices. Closing each path at its prescribed root and adding
$y_1\cdots y_ry_1$ gives a factor on the roots and the free vertices.
Closing each path at the corresponding $y_i$ gives a factor on the free
vertices alone. With the roots in a fixed order and the free vertices in the order chosen
above, these two factors give a labeled absorber for a template in
$\mathfrak T_r$. Multiplying the lower bounds $\gamma a$ gives at least
$(\gamma a)^{r^2}=a_*a^{r^2}$ of them.

For the factor conclusion, assume $r\mid|N_H(J)|$ and
$C_{\rm err}(\delta+\Delta(F)/a)+\xi\le\eta_{\rm fac}$, and set $k:=|N_H(J)|/r$.
Then $k$ is an integer, and $\kappa_0a\le k\le a$, as
$|N_H(J)|\ge(p_*^2-\varepsilon_0)a\ge p_*^2a/2$. By the paragraph after
Definition~\ref{def:cycle:weight-absorber-estimates}, with $a$ and $\kappa_0$
playing the roles of $m$ and $\lambda_0$, the estimates proved above also hold
at scale $k$, with coefficient bound $B_{\omega}\kappa_0^{1-r}$ and the same
error and absorber coefficient. There are at most $r!$ cycles on any fixed
$r$-vertex set. The error is at most $\eta_{\rm fac}=\eta_*$, and
$k\ge\kappa_0a\ge\kappa_0a_0\ge k_0$. Thus Lemma~\ref{lem:simp:profile-factor} gives a
factor from $\mathcal C_J$ on $N_H(J)$.
\end{proof}

\subsection{Marked local cycle loads}
\label{subsec:loads:marked-local}
The load \eqref{eq:loads:marked-local-potential} below is the one-hub marked
counterpart of \eqref{eq:loads:ordinary-neighbourhood}. For $v$ in a
$\pi$-invariant set $A$ with $vu\in E(H^j)$, it is the total weight of the rims
$C$ with $v\in V(C)\subseteq A$ of the marked $c$-wheels at $u$ with
$(3d,\pi)$-separated rim vertices. For $A=V$, this is the vertex sum in
Lemma~\ref{lem:completion:marked-hub-factor} with $u$ and $3d$ playing the roles of $w$ and $b$, and with the
restriction to $\mathcal C(u)$ of the coefficient function $\omega_{V,u}$ fixed
below playing the role of $\phi$.
The estimates of Lemma~\ref{lem:completion:marked-near:local} include
lower bounds on the sizes of the families $\mathcal C^A(u)$ and $\mathcal F_j^A$ defined below, and
Lemma~\ref{lem:completion:marked-estimate-changes} bounds the changes of all
three quantities.
Let\phantomsection\label{gls:marked-local-cycle-families-and-potential-vertex-loads} $c\ge8$ and $d\ge2$ be integers.
Let $P$ be a graph on $V$, let $U$ be disjoint from $V$, and let
$\pi$ be a permutation of $V$. Let
$\mathcal Q=(R^0,R^K,H^0,H^K)$ be a typed extended graph on
$(V,U,\pi)$ such that the physical image of every rim arc belongs to $E(P)$.
For $A\subseteq V$ with $\pi(A)=A$, let
$\mathcal C^K_{c,3d}(P;A)$ be the family of typed directed $c$-cycles $C$ on $A$
with exactly one type-$K$ arc, such that
\begin{equation}
\begin{gathered}
\operatorname{dist}_\pi(x,y)>3d\quad(x,y\in V(C),\ x\ne y),\\
\operatorname{phys}(e)\in E(P)\quad(e\in E(C)),\qquad |\operatorname{phys}(E(C))|=c.
\end{gathered}
\label{eq:completion:parent-marked-cycles}
\end{equation}
For an integer $b\ge0$, the family $\mathcal C^K_{c,b}(P;A)$ is defined in the same way,
with $b$ in place of $3d$.

For\phantomsection\label{gls:marked-local-cycle-families-and-potential-vertex-loads:vertex-loads} each $u\in U$, let
$\omega_{A,u}:\mathcal C^K_{c,3d}(P;A)\to\mathbb R_{\ge0}$ be a function.
Both $\mathcal C^K_{c,3d}(P;A)$ and $\omega_{A,u}$ are kept fixed as
$\mathcal Q$ varies.
As in Definition~\ref{gls:marked-wheels}, $t_C(z)$ is $K$ at the marked head of $C$ and $0$ elsewhere.
For $v\in A$ and $j\in\{0,K\}$, let
\begin{equation}
\widehat Z^A_{v,u,j}(\mathcal Q;\omega_{A,u}) :={}\sum_{\substack{C\in\mathcal C^K_{c,3d}(P;A), v\in V(C)\\t_C(v)=j}}
\omega_{A,u}(C) \prod_{e\in E(C)} \ind_{\{e\in R^{\operatorname{type}(e)}\}} \cdot \prod_{z\in
V(C)\setminus\{v\}} \ind_{\{zu\in H^{t_C(z)}\}}.
\label{eq:loads:marked-local-potential}
\end{equation}
We abbreviate this to $\widehat Z^A_{v,u,j}(\mathcal Q)$ when $\omega_{A,u}$ is fixed,
and to $\widehat Z^A_{v,u,j}$ when $\mathcal Q$ is also fixed.
This is \eqref{eq:loads:marked-potential-seed} with root $(v,u,j)$,
wheel family $\{W(C,u):C\in\mathcal C^K_{c,3d}(P;A)\}$ and coefficient
$\omega_{A,u}(C)$ at $W(C,u)$.
In this product the only omitted spoke factor is $\ind_{\{vu\in E(H^j)\}}$,
so the load does not depend on whether $vu\in E(H^j)$.

Recall the one-hub families $\mathcal C(u)$ and $\mathcal F_j(v,v';u)$ of
Section~\ref{sec:new:hub-factors}, which we use here with $b=3d$.
Let\phantomsection\label{gls:marked-local-cycle-families-and-potential-vertex-loads:actual-cycles} $\mathcal C^A(u):=\{C\in\mathcal C(u):V(C)\subseteq A\}$.
These cycles belong to $\mathcal C^K_{c,3d}(P;A)$, as the physical image of every rim arc
belongs to $E(P)$. If $vu\in E(H^j)$, then
\begin{equation*}
\widehat Z^A_{v,u,j}(\mathcal Q)
=\sum_{\substack{C\in\mathcal C^A(u),\,v\in V(C)\\ t_C(v)=j}}\omega_{A,u}(C).
\end{equation*}
For\phantomsection\label{gls:one-hub-marked-cycle-and-common-path-families:restricted} distinct $v,v'\in V$, let
$\mathcal F_j^A(v,v';u):=\{\mathbf z\in\mathcal F_j(v,v';u):z_1,\ldots,z_{c-1}\in A\}$.
As noted in Definition~\ref{def:marked:common-paths}, the root spokes $vu,v'u$
need not belong to $H^j$, and no separation between $v$ and $v'$ is imposed.

We write $\mathcal C^A(u;\mathcal Q)$ and $\mathcal F_j^A(v,v';u;\mathcal Q)$ when we wish to specify the graph in which the cycles and path tuples are counted.

\begin{lemma}
\label{lem:completion:marked-estimate-changes}
Let $c\ge8$ be an integer and let $B_{\omega}>0$. There is
$C_{\rm stab}=C_{\rm stab}(c,B_{\omega})$ such that the following holds for every integer $d\ge2$.
Let $P$ be a graph on $V$, let $\pi$ be a permutation of $V$,
and let $Y$ be disjoint from $V$.
Let $A\subseteq V$ with $a=|A|>0$ and $\pi(A)=A$, and
$\omega_{A,u}:\mathcal C^K_{c,3d}(P;A)\to[0,B_{\omega}a^{1-c}]$ for each $u\in Y$.
Let $\mathcal Q=(R^0,R^K,H^0,H^K)$ and
$\widetilde{\mathcal Q}=(\widetilde R^0,\widetilde R^K,
\widetilde H^0,\widetilde H^K)$ have rim digraphs on $A$ and
spoke graphs on $(A,Y)$, with
$E(H^0)\cap E(H^K)=E(\widetilde H^0)\cap E(\widetilde H^K)=\varnothing$.
The physical image of every rim arc in either $\mathcal Q$ or
$\widetilde{\mathcal Q}$ belongs to $E(P[A])$.
In $\mathcal Q\triangle\widetilde{\mathcal Q}$ the symmetric differences
of arcs and spokes are taken within each type, retaining arc
directions. The quantity $\Delta_*$ is the larger of the maximum auxiliary
and physical incidence degrees, in which every changed arc and spoke is counted separately.
If $t\ge0$ and $\Delta_*(\mathcal Q\triangle\widetilde{\mathcal Q})\le t$, then
\begin{equation*}
\begin{aligned}
 |\widehat Z^A_{v,u,j}(\widetilde{\mathcal Q};\omega_{A,u})
       -\widehat Z^A_{v,u,j}(\mathcal Q;\omega_{A,u})|
 &\le C_{\rm stab}t/a &&\substack{v\in A,\ u\in Y,\\j\in\{0,K\}},\\
 \bigl||\mathcal C^A(u;\widetilde{\mathcal Q})|
              -|\mathcal C^A(u;\mathcal Q)|\bigr|
 &\le C_{\rm stab}t a^{c-1} &&(u\in Y),\\
 \bigl||\mathcal F_j^A(v,v';u;\widetilde{\mathcal Q})|
              -|\mathcal F_j^A(v,v';u;\mathcal Q)|\bigr|
 &\le C_{\rm stab}t a^{c-2} &&\substack{v\ne v'\in A,\ u\in Y,\\j\in\{0,K\}}.
\end{aligned}
\end{equation*}
\end{lemma}
\begin{proof}
Let $C_{\rm stab}$ be the constant of
Lemma~\ref{lem:completion:marked-wheel-changes} for $c$ and $B_{\omega}$. Fix
$u\in Y$, and let $\mathcal Q_u$ and $\widetilde{\mathcal Q}_u$ be $\mathcal Q$
and $\widetilde{\mathcal Q}$ with their spoke graphs restricted to
$A\times\{u\}$. We apply Lemma~\ref{lem:completion:marked-wheel-changes} to
$\mathcal Q_u,\widetilde{\mathcal Q}_u$, with $A$, $\{u\}$, $P[A]$, $\pi|_A$,
$3d$, $\{W(C,u):C\in\mathcal C^K_{c,3d}(P;A)\}$ and $W(C,u)\mapsto\omega_{A,u}(C)$
playing the roles of $V$, $U$, $P$, $\pi$, $b$, $\mathcal W_0$ and $w_0$.
As $\pi(A)=A$, the map $\pi|_A$ is a permutation of $A$ with the same
distances and physical images on $A$ as $\pi$. Also $a>0$ and
$|\{u\}|=1\le2a$. The arcs and spokes of $\mathcal Q_u$ and
$\widetilde{\mathcal Q}_u$ lie in $\mathfrak E_{P[A]}$, as their rim arcs have
physical images in $E(P[A])$ and their spokes join $A$ to $u$, and their spoke
types are edge-disjoint. By \eqref{eq:completion:parent-marked-cycles}, the
wheels $W(C,u)$ with $C\in\mathcal C^K_{c,3d}(P;A)$ have their typed arcs and spokes in
$\mathfrak E_{P[A]}$, distinct loopless physical edges and
$(3d,\pi)$-separated rim vertices, as
Definition~\ref{def:marked:potential-loads} requires. Their weights are at
most $B_{\omega}a^{1-c}$, and
$\Delta_*(\mathcal Q_u\triangle\widetilde{\mathcal Q}_u)
\le\Delta_*(\mathcal Q\triangle\widetilde{\mathcal Q})\le t$.

For $v\in A$ and $j\in\{0,K\}$, we have
$\widehat Z^A_{v,u,j}(\mathcal Q)=\widehat L_{(v,u,j)}(\mathcal Q_u)$, as noted
after \eqref{eq:loads:marked-local-potential}, since only the spokes at $u$
occur in this load. As the rim digraphs of $\mathcal Q$ are on $A$ and only the
spokes at $u$ occur, $\mathcal C^A(u;\mathcal Q)=\mathcal C(u,u;\mathcal Q_u)$ and,
for distinct $v,v'\in A$,
$\mathcal F_j^A(v,v';u;\mathcal Q)=\mathcal F_j(v,v';u,u;\mathcal Q_u)$. The
same identities hold for $\widetilde{\mathcal Q}$. So the three bounds of
Lemma~\ref{lem:completion:marked-wheel-changes}, the last two with $u'=u$, are
the three inequalities of the lemma at $u$.
\end{proof}

\subsection{Triangle endpoint families}
For $r=3$, the path of length $r-2$ that completes a wheel at a rim vertex $x$
(Section~\ref{sec:overview:completion}) would be a single rim edge. So instead of the
pairs of Lemma~\ref{lem:pr:ordinary-endpoints}, we choose triangles of a hub
and two rim neighbors of $x$. Lemma~\ref{lem:completion:triangle-load-changes}
bounds the changes of the loads \eqref{eq:loads:triangular-endpoints}, and
Lemma~\ref{lem:completion:triangle-endpoint-factor} gives the estimates and,
under its size and error conditions, the factor.

Let\phantomsection\label{gls:triangle-endpoint-families-and-loads} $A,B$ be disjoint, let $x$ be a vertex outside $B$, and
let $P$ be a graph on $A\cup\{x\}$. Let $a:=|A|$, $b:=|B|$ and $P_x:=N_P(x;A)$.
Let $F$ be a graph on $A\cup\{x\}$. We write $P_x^{\rm el}:=P_x\setminus N_F(x)$ and
$\mathcal E_x:=E(P[P_x^{\rm el}])\setminus E(F)$.
For $R\subseteq P-E(F)$ and $H\subseteq(A\cup\{x\})\times B$, let $S_x:=N_R(x;A)$ and
$T_x:=N_H(x;B)$. These are the sets $P_x^{\rm el}$, $S_x$ and $T_x$ of
Section~\ref{sec:endpoints:pairs-and-assignments}, with $P-E(F)$ playing the role of $P_{\rm el}$. The family $\mathcal T_x$ consists of triangles with one hub
$u\in T_x$, two rim vertices $v,w\in S_x$, and edges
$vw\in R$, $vu,wu\in H$, with $vw\in\mathcal E_x$.
Since $v,w\in S_x$ and $u\in T_x$, the rim edges $xv,xw$ and the spoke $xu$ complete this triangle to a wheel with hub $u$ and rim $xvwx$. A triangle factor on $T_x\cup S_x$ from $\mathcal T_x$ therefore gives wheels covering every rim edge from $x$ to $S_x$ and every spoke from $x$ to $T_x$ exactly once.

For\phantomsection\label{gls:triangle-endpoint-families-and-loads:endpoint-loads} any fixed function
$\phi_x:B\times\mathcal E_x\to\mathbb R_{\ge0}$, write
$\phi_x(u,v,w):=\phi_x(u,\{v,w\})$.
For a triangle $T\in\mathcal T_x$ on $\{u,v,w\}$, with $u\in T_x$,
we also write $\phi_x(T):=\phi_x(u,\{v,w\})$.
We write $I^R_{yz}:=\ind_{\{yz\in E(R)\}}$ and
$I^H_{yu}:=\ind_{\{yu\in E(H)\}}$. The potential endpoint loads are
\Needspace{7\baselineskip}
\begin{equation}\label{eq:loads:triangular-endpoints}
 \begin{split}
 Z_{x,v}(R,H;\phi_x)&:=\sum_{\substack{w:\,vw\in\mathcal E_x\\u\in B}}
 \phi_x(u,v,w)I^R_{xw}I^R_{vw}I^H_{xu}I^H_{vu}I^H_{wu},\\
 Z_{x,u}(R,H;\phi_x)&:=\sum_{vw\in\mathcal E_x}
 \phi_x(u,v,w)I^R_{xv}I^R_{xw}I^R_{vw}I^H_{vu}I^H_{wu}.
 \end{split}
\end{equation}
We write $Z_{x,v},Z_{x,u}$ when $R,H,\phi_x$ are fixed.
Here, $v\in P_x^{\rm el}$ and $u\in B$. Each unordered edge $vw$ is counted
once in $Z_{x,u}$. The products defining $Z_{x,v}$ and $Z_{x,u}$ omit
$I^R_{xv}$ and $I^H_{xu}$, respectively, so neither sum depends on whether
its root edge is present. If $xv\in E(R)$,
then $Z_{x,v}$ is the sum of $\phi_x(T)$ over the triangles $T\in\mathcal T_x$
containing $v$. If $xu\in E(H)$, then $Z_{x,u}$ is the sum over those
containing $u$.
The edge set $\mathcal E_x$ and the function $\phi_x$ remain fixed as
$R,H$ vary.

\begin{lemma}
\label{lem:completion:triangle-load-changes}
Let $B_{\omega}>0$. There is $C_{\rm stab}=C_{\rm stab}(B_{\omega})$ such that the following holds.
Let $A,B$ be disjoint sets with $a:=|A|>0$ and $0<|B|\le2a$.
Let $x\notin B$, let $P,F$ be graphs on $A\cup\{x\}$, and let
$P_x^{\rm el}$ and $\mathcal E_x$ be as defined above.
Fix $\phi_x:B\times\mathcal E_x\to[0,B_{\omega}a^{-2}]$.
Let $\mathcal Q=(R,H)$ and
$\widetilde{\mathcal Q}=(\widetilde R,\widetilde H)$ be extended
subgraphs of $(P-E(F),(A\cup\{x\})\times B)$.
If $t\ge0$ and $\Delta_*(\mathcal Q\triangle\widetilde{\mathcal Q})\le t$,
then the loads in \eqref{eq:loads:triangular-endpoints} satisfy
\begin{equation*}
\begin{aligned}
 |Z_{x,v}(\widetilde R,\widetilde H;\phi_x)-Z_{x,v}(R,H;\phi_x)|
 &\le C_{\rm stab}t/a &&(v\in P_x^{\rm el}),\\
 |Z_{x,u}(\widetilde R,\widetilde H;\phi_x)-Z_{x,u}(R,H;\phi_x)|
 &\le C_{\rm stab}t/a &&(u\in B).
\end{aligned}
\end{equation*}
\end{lemma}
\begin{proof}
Recall from \eqref{eq:loads:triangular-endpoints} that
\begin{equation*}
 \begin{split}
 Z_{x,v}&=\sum_{\substack{w:\,vw\in\mathcal E_x\\u\in B}}
 \phi_x(u,v,w)I^R_{xw}I^R_{vw}I^H_{xu}I^H_{vu}I^H_{wu},\\
 Z_{x,u}&=\sum_{vw\in\mathcal E_x}
 \phi_x(u,v,w)I^R_{xv}I^R_{xw}I^R_{vw}I^H_{vu}I^H_{wu}.
 \end{split}
\end{equation*}
For $Z_{x,v}$ the free vertices are $w\in A$ and $u\in B$.
For $Z_{x,u}$ they are $v,w\in A$.
Each product has five edge indicators and omits $I^R_{xv}$ or
$I^H_{xu}$, respectively. In $Z_{x,u}$ we enumerate each unordered edge $vw$
once, using a fixed ordering of $A$. In either sum, each tuple
of free vertices indexes at most one summand, so $1$, and hence $2$, is a
valid multiplicity bound.
Lemma~\ref{lem:pr:weighted-count-change}, with $2$, $5$, $2$, $B_{\omega}$ and
$t$ playing the roles of $f$, $q$, $J$, $B_Z$ and $u_{\rm ch}$, proves the
inequalities with $C_{\rm stab}:=K_{\rm prod}(2,5,2,B_{\omega})$.
\end{proof}

For $\mathcal T_x$, the root triples
$X\in\mathcal R_2(T_x,S_x)$ in \eqref{eq:roots:two-classes} have
one vertex in $T_x$ and two in $S_x$.
A member of $\mathcal A_{\mathcal T_x}(X)$ specifies two factors from
$\mathcal T_x$, on nine free vertices and on their union with $X$. The free
vertices avoid $X$, with three in $T_x$ and six in $S_x$. Vertex orderings and
choices of triangles from $\mathcal T_x$ are counted as in
\eqref{eq:paired-absorbers:two-classes}, with $3$, $T_x$ and $S_x$ playing the roles of $c$, $A$ and $B_1$.

\Needspace{8\baselineskip}
\begin{lemma}
\label{lem:completion:triangle-endpoint-factor}
Let $\alpha,\kappa,p_*>0$ and $B_{\lambda}>1$.
There are
\begin{equation*}
 C,a_*,\eta_{\rm fac},\varepsilon_0,\tau_0>0,\qquad B_{\omega}>1
\end{equation*}
and $a_0\in\mathbb N$ such that the following holds for
$0<\varepsilon\le\varepsilon_0$ and $\delta,\xi\ge0$.

Let $A,B$ be disjoint sets, $a=|A|\ge a_0$, $b=|B|$, let
$x\notin B$, let $P,F$ be graphs on $A\cup\{x\}$,
$R\subseteq P-E(F)$ and $H\subseteq(A\cup\{x\})\times B$.

Let $P_x$, $P_x^{\rm el}$, $\mathcal E_x$, $S_x$, $T_x$ and $\mathcal T_x$ be as defined above, and
let $\lambda_x:E(P[P_x])\to\mathbb R_{>0}$.

Assume $\Delta(F)\le\tau_0 a$.
Suppose $\kappa a\le b\le a$, $q,s\in[p_*,1]$,
\begin{equation*}
 \delta(P[A])\ge(3/4+\alpha)a,\qquad
 |P_x|\ge(3/4+\alpha)a,\qquad
 q|P_x|/(2bs)=1\pm \delta.
\end{equation*}

Assume that $\lambda_x$ is a perfect fractional matching of $P[P_x]$ and that
$(B_{\lambda}a)^{-1}\le\lambda_x(e)\le B_{\lambda}/a$ for every $e\in E(P[P_x])$.
Suppose
\begin{equation}
 |A\cap N_R(S)\cap N_H(J)|
 \ge q^{|S|}s^{|J|}|A\cap N_{P-E(F)}(S)|-\varepsilon a
 \label{eq:local:triangle-row-bounds}
\end{equation}
for $x\in S\subseteq A\cup\{x\}$, $J\subseteq B$ with
$|S|\le3$, $|J|\le2$ and $|S|+|J|\le4$. Suppose also
\begin{equation}
 |B\cap N_H(S)|\ge(s^{|S|}-\varepsilon)b
 \quad(x\in S\subseteq A\cup\{x\},\ |S|\in\{1,3\},\ E(F[S])=\varnothing).
 \label{eq:local:triangle-index-bounds}
\end{equation}

For $u\in B$ and $vw\in\mathcal E_x$, let
$\phi_x(u,v,w):=\lambda_x(vw)/(bq^2s^3)$. Define
\begin{equation*}
 m_{x,v}:=\sum_{w:\,vw\in\mathcal E_x}\lambda_x(vw)\quad(v\in P_x^{\rm el}),
 \qquad m_{x,u}:=\frac{q}{bs}\sum_{e\in\mathcal E_x}\lambda_x(e)\quad(u\in B).
\end{equation*}
Suppose the loads in \eqref{eq:loads:triangular-endpoints} satisfy
$Z_{x,v}=m_{x,v}\pm\xi$ for $v\in P_x^{\rm el}$ and $Z_{x,u}=m_{x,u}\pm\xi$
for $u\in B$. Then the weighting $\phi_x|_{\mathcal T_x}$ satisfies
\begin{equation}
\begin{gathered}
 B_{\omega}^{-1}a^{-2}\le\phi_x(T)\le B_{\omega}a^{-2}\quad(T\in\mathcal T_x),\\
 \sum_{\substack{T\in\mathcal T_x\\z\in T}}\phi_x(T)=1\pm (\delta+C\Delta(F)/a+\xi)\quad(z\in S_x\cup T_x),\\
 |\mathcal A_{\mathcal T_x}(X)|\ge a_*a^9
       \quad(X\in\mathcal R_2(T_x,S_x)).
\end{gathered}
\label{eq:local:triangle-weighted-family}
\end{equation}
If, in addition, $|S_x|=2|T_x|$ and $\delta+C\Delta(F)/a+\xi\le\eta_{\rm fac}$, then $\mathcal T_x$ contains a factor of $S_x\cup T_x$.
\end{lemma}
\Needspace{5\baselineskip}
\begin{proof}
We may assume $\kappa,p_*\le1$, as $\kappa a\le b\le a$ and $q\in[p_*,1]$.
Set $B_{\omega}:=B_{\lambda}\kappa^{-1}p_*^{-5}$,
$C:=\max\{2B_{\lambda},(1+B_{\lambda}/2)/(\kappa p_*)\}$,
$\gamma:=\kappa p_*^4/16$, $a_*:=\gamma^9$ and $\lambda_0:=\kappa p_*/2$. Let
$\eta_*$ and $k_0$ be the constants of Lemma~\ref{lem:simp:profile-factor}
with $2$, $(1,2)$, $1$, $\mathcal T^{\rm all}_{(1,2)}$, $a_*$ and
$B_{\omega}\lambda_0^{-2}$ playing the roles of $s$, $(a_1,a_2)$, $J$,
$\mathcal T$, $a$ and $B$, where $\mathcal T^{\rm all}_{(1,2)}$ is the family
of Section~\ref{gls:all-absorber-templates}, which depends only on the
class sizes. Set $\eta_{\rm fac}:=\eta_*$, $\varepsilon_0:=\gamma$,
$\tau_0:=\gamma/16$ and $a_0:=\lceil\max\{k_0/\lambda_0,16/\gamma\}\rceil$.
We verify \eqref{eq:local:triangle-weighted-family}.
The coefficient bounds follow from $\kappa a\le b\le a$,
$q,s\in[p_*,1]$ and the bounds on $\lambda_x$.
For $v\in P_x^{\rm el}$, the edges omitted from the sum defining $m_{x,v}$
join $v$ to $N_F(x)\cup N_F(v)$, so
$0\le1-m_{x,v}\le2B_{\lambda}\Delta(F)/a$.
Writing $M_x:=\sum_{e\in\mathcal E_x}\lambda_x(e)$, we also have
\begin{equation*}
 0\le |P_x|/2-M_x\le(1+B_{\lambda}/2)\Delta(F),\qquad m_{x,u}=qM_x/(bs)\quad(u\in B).
\end{equation*}
Indeed, deleting $N_F(x)\cap P_x$ removes weight at most $\Delta(F)$,
since the $\lambda_x$-weights of the edges incident with each vertex of $P[P_x]$ sum to one. The remaining edges of
$F[P_x]$ have total weight at most $B_{\lambda}\Delta(F)/2$.
Using $q\le1$, $b\ge\kappa a$, $s\ge p_*$, $q|P_x|/(2bs)=1\pm \delta$ and
$C\ge(1+B_{\lambda}/2)/(\kappa p_*)$, we obtain
$m_{x,u}=1\pm (\delta+C\Delta(F)/a)$.
As $R\subseteq P-E(F)$, we have $S_x\subseteq P_x^{\rm el}$. For $v\in S_x$ the root
edge $xv$ is present, so, by the paragraph after
\eqref{eq:loads:triangular-endpoints}, the triangles of $\mathcal T_x$ containing
$v$ have total weight $Z_{x,v}=m_{x,v}\pm\xi$. In the same way, for $u\in T_x$
the root edge $xu$ is present, and the triangles of $\mathcal T_x$ containing $u$
have total weight $Z_{x,u}=m_{x,u}\pm\xi$. With the estimates for $m_{x,v}$ and
$m_{x,u}$, this gives total triangle weight $1\pm(\delta+C\Delta(F)/a+\xi)$
at every vertex of $S_x\cup T_x$, as required
in~\eqref{eq:local:triangle-weighted-family}.

To prove that $|\mathcal A_{\mathcal T_x}(X)|\ge a_*a^9$, fix $X=\{u_0,v_1,v_2\}\in\mathcal R_2(T_x,S_x)$, where $u_0\in T_x$ and $v_1,v_2\in S_x$.
We choose a triangle $\{u_3,y_1,y_2\}$ with $u_3\in T_x$,
$y_1,y_2\in S_x$, $y_1y_2\in E(R)$ and $y_1u_3,y_2u_3\in E(H)$.
Equation~\eqref{eq:local:triangle-index-bounds} with $S=\{x\}$ supplies
$u_3$, and \eqref{eq:local:triangle-row-bounds} with
$(S,J)=(\{x\},\{u_3\})$ and $(\{x,y_1\},\{u_3\})$ supplies $y_1,y_2$,
respectively.
Every free rim vertex is distinct from $x,v_1,v_2$ and all earlier free
rim vertices, and is adjacent in $F$ to none of these vertices.
New hubs are distinct from all earlier hubs.

We next choose $z_1,z_2\in S_x$ such that
$\{u_0,z_1,z_2\},\{u_3,z_1,z_2\}\in\mathcal T_x$.
Thus $z_1,z_2$ are adjacent in $R$ and both have spokes to $u_0,u_3$.
The two choices use
\eqref{eq:local:triangle-row-bounds} with
$(S,J)=(\{x\},\{u_0,u_3\})$ and $(\{x,z_1\},\{u_0,u_3\})$.
For each $i=1,2$, equation~\eqref{eq:local:triangle-index-bounds}
with $S=\{x,v_i,y_i\}$ supplies $u_i$.
The choices of $v_i\in S_x$ and $y_i$ ensure
$E(F[\{x,v_i,y_i\}])=\varnothing$.
We choose $z_i'\in N_R(x;A)\cap N_R(v_i;A)\cap N_R(y_i;A)\cap N_H(u_i)$.
The set $P_x\cap N_P(v_i;A)\cap N_P(y_i;A)$ has size at least
$|P_x|+d_P(v_i;A)+d_P(y_i;A)-2a\ge(1/4+3\alpha)a$. The other
intersections
of neighborhoods in $P$ used above have size at least $(1/2+2\alpha)a$.
Equation~\eqref{eq:local:triangle-row-bounds}, with
$(S,J)=(\{x,v_i,y_i\},\{u_i\})$, supplies $z_i'$.
Replacing $P$ by $P-E(F)$ removes at most $|S|\Delta(F)\le3\tau_0a$ vertices
from each of these intersections. As $q,s\ge p_*$,
\eqref{eq:local:triangle-row-bounds} and \eqref{eq:local:triangle-index-bounds}
give at least $p_*^4(1/4-3\tau_0)a-\varepsilon a\ge2\gamma a$ candidates for
each free rim vertex and at least $(p_*^3-\varepsilon)\kappa a\ge2\gamma a$
for each new hub, by the values of $\varepsilon_0$ and $\tau_0$. Excluding the
roots, the previously chosen vertices and their neighbors in $F$ removes at
most $8(1+\Delta(F))\le\gamma a$ candidates for a rim vertex, as $a\ge a_0$,
and at most $3$ for a hub. So every choice has at least $\gamma a$
possibilities.

The free vertices are the six rim vertices
$y_1,y_2,z_1,z_2,z_1',z_2'$ and the three hubs $u_1,u_2,u_3$.
The four triangles $\{u_3,y_1,y_2\}$,
$\{u_0,z_1,z_2\}$ and $\{u_i,v_i,z_i'\}$ for $i=1,2$
cover the roots and all free vertices. The three triangles
$\{u_3,z_1,z_2\}$ and $\{u_i,y_i,z_i'\}$ cover exactly the free
vertices. To record the resulting paired absorber, order the roots as $(u_0,v_1,v_2)$ and their partners as $(u_3,y_1,y_2)$. The corresponding ordered pairs of free vertices are $(z_1,z_2)$, $(u_1,z_1')$ and $(u_2,z_2')$. The tuple thus records every choice, giving at least $(\gamma a)^9=a_*a^9$ distinct members of $\mathcal A_{\mathcal T_x}(X)$. The construction allows $v_1v_2\in E(F)$.
For the factor conclusion assume $|S_x|=2|T_x|$ and
$\delta+C\Delta(F)/a+\xi\le\eta_{\rm fac}$.
By \eqref{eq:local:triangle-index-bounds} with $S=\{x\}$, $k:=|T_x|$
satisfies $k\ge(s-\varepsilon)b\ge\lambda_0a$, and $k\le b\le a$.
By~\eqref{eq:paired-absorbers:template-bound} for
$\mathcal T^{\rm all}_{(1,2)}$, each $X\in\mathcal R_2(T_x,S_x)$ has at least
$a_*a^9$ labeled absorbers. So $\phi_x|_{\mathcal T_x}$ has cycle weight and
absorber estimates at scale $a$ for $\mathcal T^{\rm all}_{(1,2)}$, with classes
$(T_x,S_x)$, error $\delta+C\Delta(F)/a+\xi$, coefficient bound $B_{\omega}$
and absorber coefficient $a_*$. By the paragraph after
Definition~\ref{def:cycle:weight-absorber-estimates}, with $a$ playing the role of
$m$, these estimates also hold at scale $k$ with coefficient bound
$B_{\omega}\lambda_0^{-2}$. A triangle of $\mathcal T_x$ is determined by its
vertex set, the error is at most $\eta_{\rm fac}=\eta_*$, and
$k\ge\lambda_0a\ge\lambda_0a_0\ge k_0$. Thus Lemma~\ref{lem:simp:profile-factor} applies
at scale $k$, with $T_x$ and $S_x$ playing the roles of $V_1$ and $V_2$, and gives the required
triangle factor.
\end{proof}

\subsection{Common-neighborhood and local extension bounds}
The bounds
\eqref{eq:extensions:ordinary-input}--\eqref{eq:extensions:marked-index-input}
depend on neighborhoods in $P$ and on the densities, and the greedy choices of
new vertices need lower bounds of the form $\beta_*a$ and $\beta_*b$. In Lemma~\ref{lem:completion:local-extensions}, $k_r$
satisfies $\delta_{C_r}\ge1-1/k_r$ by Proposition~\ref{prop:four:lower}, so the
degree bound $(\delta_{C_r}+\alpha)a$ in $P$ gives every set of at most $k_r$
vertices at least $\alpha a$ common neighbors in $A$. The extension sets of
Lemma~\ref{lem:completion:marked-local-extensions} prescribe at most two rim
vertices, so it needs only the degree bound $(1/2+\alpha)a$ in $P$.

\Needspace{8\baselineskip}
\begin{lemma}
\label{lem:completion:local-extensions}
Let $\alpha>0$, $0<\varrho_*,s_*\le1$ and let $r\ge3$ be an integer.
There are $\beta_*,\varepsilon_0>0$ such that for every integer $d\ge2$
there is $a_0\in\mathbb N$ with the following property.
Let $0\le\varepsilon\le\varepsilon_0$, $\varrho\in[\varrho_*,1]$,
$s\in[s_*,1]$ and $a\ge a_0$.
Let $P$ be a graph on $V$ and let $\pi$ be a permutation of $V$.
Let $P_{\rm el}:=P-E(F_{\pi,\le3d})$, where $F_{\pi,\le3d}$ joins distinct vertices at
$\pi$-distance at most $3d$.
Let $\mathcal Q=(R,H)$ be an ordinary extended graph on $V,U$ with $R\subseteq P_{\rm el}$.
Let $A\subseteq V$, $B\subseteq U$ satisfy $|A|=a$ and $|B|=b$.
Let $q:=\varrho s$, and let $k_3:=4$, $k_4:=3$ and $k_r:=2$ for $r\ge5$, as in
Theorem~\ref{thm:new:ordinary-relative-absorber}.
Assume $d_P(v;A)\ge(\delta_{C_r}+\alpha)a$ for $v\in V$ and
\begin{equation}
\begin{aligned}
 |A\cap N_R(S)\cap N_H(J)|
 &\ge q^{|S|}s^{|J|}|A\cap N_{P_{\rm el}}(S)|-\varepsilon a
 &&(|S|\le k_r,\ |J|\le2),\\
 |B\cap N_H(S)|&\ge(s^{|S|}-\varepsilon)b
 &&(|S|\le r+6,\ E(F_{\pi,\le3d}[S])=\varnothing),
\end{aligned}
\label{eq:extensions:ordinary-input}
\end{equation}
for all $S\subseteq V$ and $J\subseteq U$ in the indicated ranges. Then
\begin{enumerate}[label=\textup{(\roman*)}]
\item\label{item:extensions:ordinary-vertex}
for $S\subseteq V$, $J\subseteq U$ with $|S|\le k_r$ and $|J|\le2$, $|A\cap N_R(S)\cap N_H(J)|\ge\beta_*a$, and
\item\label{item:extensions:ordinary-index}
for every $(3d,\pi)$-separated $S\subseteq V$ with $|S|\le r+6$, $|B\cap N_H(S)|\ge\beta_*b$. \end{enumerate}

\end{lemma}
\begin{proof}
Proposition~\ref{prop:four:lower} gives $\delta_{C_r}\ge1-1/k_r\ge1/2$.
We may assume $\alpha<1/2$, since $d_P(v;A)<a$ for $v\in A$. Set
$q_*:=\varrho_*s_*$, $\beta_*:=\min\{\alpha q_*^{k_r}s_*^2/4,s_*^{r+6}/2\}$
and $\varepsilon_0:=\beta_*$, and for $d\ge2$ set
$a_0:=\lceil12dk_r/\alpha\rceil$.
For $h=|S|\le k_r$, the degree assumption gives
$|A\cap N_P(S)|\ge\bigl(1-h(1-\delta_{C_r}-\alpha)\bigr)a \ge\alpha a$. Since $\Delta(F_{\pi,\le3d})\le6d$, it follows that
$|A\cap N_{P_{\rm el}}(S)|\ge\alpha a-6dh\ge\alpha a/2$.
The first inequality in \eqref{eq:extensions:ordinary-input} now gives
$|A\cap N_R(S)\cap N_H(J)| \ge(q_*^{k_r}s_*^2\alpha/2-\varepsilon)a\ge\beta_*a$. The second inequality gives
$|B\cap N_H(S)|\ge(s_*^{r+6}-\varepsilon)b\ge\beta_*b$
for every separated $S$ in \ref{item:extensions:ordinary-index}.
\end{proof}

\paragraph{One- and two-edge extension sets.}
\label{sec:common:inner-extensions}
Let\phantomsection\label{gls:one-and-two-edge-extension-sets} $V,U$ be disjoint, let $\pi$ be a permutation of $V$, and let
$\mathcal Q=(R^0,R^K,H^0,H^K)$ be a typed extended graph on $(V,U,\pi)$.
For $A\subseteq V$, $v,w\in V$ and $u\in U$, let
\begin{equation*}
N_j(v,u;A):=\{z\in A:vz\in E(R^j),\ zu\in E(H^j)\}
 \quad(j\in\{0,K\}),
\end{equation*}
\begin{equation*}
N_{00}(v,w,u;A)
 :=\{z\in A:vz,zw\in E(R^0),\ zu\in E(H^0),\ |\{v,z,w\}|=3\},
\end{equation*}
and
\begin{equation*}
N_{0K}(v,w,u;A)
 :=\{z\in A:vz\in E(R^0),\ zw\in E(R^K),\ zu\in E(H^0),
                    \ |\{v,z,\pi(w)\}|=3\}.
\end{equation*}
For $z\in N_j(v,u;A)$, the arc $v\to z$ and spoke $zu$ both have type $j$. The sets $N_{00}(v,w,u;A)$ and $N_{0K}(v,w,u;A)$ give the choices of $z\in A$ for two successive arcs $v\to z$ and $z\to w$ and an unmarked spoke $zu$. The second arc is unmarked in $N_{00}$ and marked in $N_{0K}$.
The cardinality conditions make the two physical rim edges distinct. These edges are $\{v,z\},\{z,w\}$ for $N_{00}$ and
$\{v,z\},\{z,\pi(w)\}$ for $N_{0K}$. In particular,
$N_{00}=\varnothing$ if $v=w$, and $N_{0K}=\varnothing$ if $v=\pi(w)$.

\Needspace{8\baselineskip}
\begin{lemma}
\label{lem:completion:marked-local-extensions}
Let $\alpha>0$, $0<\varrho_*,s_*\le1$ and let $c\ge8$ be an integer.
There are $\beta_*,\varepsilon_0>0$ such that for every integer $d\ge2$
there is $a_0\in\mathbb N$ with the following property.
Let $0\le\varepsilon\le\varepsilon_0$, $\varrho\in[\varrho_*,1]$,
$s\in[s_*,1]$ and $a\ge a_0$.
Let $P$ be a graph on $V$ and let $\pi$ be a permutation of $V$.
Let $\mathcal Q=(R^0,R^K,H^0,H^K)$ be a typed extended graph on $(V,U,\pi)$
whose physical rim edges lie in $P$.
Let $A\subseteq V$, $B\subseteq U$ satisfy
$\pi(A)=A$, $|A|=a$ and $|B|=b$.
Assume $d_P(v;A)\ge(1/2+\alpha)a$ for $v\in V$.
Let $t:=s/(c-1)$, $p:=\varrho s/2$ and $p_K:=\varrho t/2$.
Recall from \eqref{eq:endpoints:potential-rims} in Definition~\ref{def:endpoints:assignment-graphs}
the digraphs $\overline R^0,\overline R^K$ on $V$: for $j\in\{0,K\}$, an arc $x\to y$ belongs to
$\overline R^j$ exactly when $\operatorname{dist}_\pi(x,y)>3d$ and its physical edge
($xy$ for $j=0$, $x\pi(y)$ for $j=K$) lies in $P$.
Let $p_0:=p$, $s_0:=s$ and $s_K:=t$.
Assume, for all $v,w\in V$ and $u\in U$, that
\begin{equation}
\begin{aligned}
 |N_j(v,u;A)|&\ge p_js_j|A\cap N_{\overline R^j}^+(v)|-\varepsilon a
       &&(j\in\{0,K\}),\\
 |N_{00}(v,w,u;A)|&\ge p^2s
       |A\cap N_{\overline R^0}^+(v)\cap N_{\overline R^0}^-(w)|
       -\varepsilon a &&(v\ne w),\\
 |N_{0K}(v,w,u;A)|&\ge p\,p_K\,s
       |A\cap N_{\overline R^0}^+(v)\cap N_{\overline R^K}^-(w)|
       -\varepsilon a &&(v\ne\pi(w)).
\end{aligned}
\label{eq:extensions:marked-vertex-input}
\end{equation}
Assume also
\begin{equation}
 |B\cap N_{H^0}(S_0)\cap N_{H^K}(S_K)|
 \ge\bigl(s^{|S_0|}t^{|S_K|}-\varepsilon\bigr)b
 \label{eq:extensions:marked-index-input}
\end{equation}
for disjoint $S_0,S_K\subseteq V$ with $(3d,\pi)$-separated union
of size at most $3$. Then
\begin{enumerate}[label=\textup{(\roman*)}]
\item\label{item:extensions:marked-vertex}
for $v,w\in V$ and $u\in U$,
\begin{equation*}
\begin{aligned}
 |N_j(v,u;A)|&\ge\beta_*a \quad (j\in\{0,K\}),\qquad
 |N_{00}(v,w,u;A)|\ge\beta_*a \quad(v\ne w),\\
 |N_{0K}(v,w,u;A)|&\ge\beta_*a \quad(v\ne\pi(w)),
\end{aligned}
\end{equation*}
and
\item\label{item:extensions:marked-index}
for every disjoint $S_0,S_K\subseteq V$ whose union is
$(3d,\pi)$-separated and has size at most $3$, we have $|B\cap N_{H^0}(S_0)\cap N_{H^K}(S_K)|\ge\beta_*b$. \end{enumerate}

\end{lemma}
\begin{proof}
We may assume $\alpha<1/2$, since $d_P(v;A)<a$ for $v\in A$. Set
$p_{\min}:=\varrho_*s_*/(2(c-1))$, $\beta_*:=\alpha p_{\min}^3/2$ and
$\varepsilon_0:=\beta_*$, and for $d\ge2$ set
$a_0:=\lceil(24d+4)/\alpha\rceil$. The definitions of $p,p_K,s,t$
give $p_{\min}\le\min\{p,p_K,s,t\}$.
For \ref{item:extensions:marked-vertex}, to apply
\eqref{eq:extensions:marked-vertex-input}, we first bound
the following neighborhoods in $P$, without the separation restrictions:
\begin{equation*}
\begin{array}{c|c}
 N_0(v,u;A)&A\cap N_P(v)\\
 N_K(v,u;A)&A\cap\pi^{-1}(N_P(v))\\
 N_{00}(v,w,u;A)&A\cap N_P(v)\cap N_P(w)\\
 N_{0K}(v,w,u;A)&A\cap N_P(v)\cap N_P(\pi(w)).
\end{array}
\end{equation*}
The first two sets in the right column have size at least
$(1/2+\alpha)a$, using $\pi(A)=A$ for the second.
The last two sets have size at least $2\alpha a$.
To obtain the neighborhoods in $\overline R^0,\overline R^K$,
we exclude $z$ with $\operatorname{dist}_\pi(v,z)\le3d$ and,
in the last two rows, also $z$ with $\operatorname{dist}_\pi(z,w)\le3d$.
Each distance ball has at most $6d+1$ vertices, so the total loss
is at most $\ell:=12d+2\le\alpha a/2$.

Replacing the neighborhoods of $P$ in the right column by the
corresponding neighborhoods of $\overline R^0,\overline R^K$
therefore leaves at least $(1/2+\alpha)a-\ell$ choices in the
first two rows and $2\alpha a-\ell$ choices in the last two rows.
The multipliers in \eqref{eq:extensions:marked-vertex-input}
are $ps,p_Kt,p^2s,p\,p_K\,s$, respectively, and each is at least
$p_{\min}^3$. As $\varepsilon\le\beta_*$,
\begin{equation*}
\begin{aligned}
 |N_j(v,u;A)|
 &\ge p_{\min}^3((1/2+\alpha)a-\ell)-\varepsilon a
       \ge\beta_*a &&(j\in\{0,K\}),\\
 |N_{00}(v,w,u;A)|
 &\ge p_{\min}^3(2\alpha a-\ell)-\varepsilon a
       \ge\beta_*a &&(v\ne w),\\
 |N_{0K}(v,w,u;A)|
 &\ge p_{\min}^3(2\alpha a-\ell)-\varepsilon a
       \ge\beta_*a &&(v\ne\pi(w)).
\end{aligned}
\end{equation*}
For \ref{item:extensions:marked-index}, let $h:=|S_0|+|S_K|\le3$.
Equation~\eqref{eq:extensions:marked-index-input} gives
$|B\cap N_{H^0}(S_0)\cap N_{H^K}(S_K)|
\ge(p_{\min}^h-\varepsilon)b\ge\beta_*b$.
\end{proof}

\section{Bounded marked wheel absorbers with fixed spoke types}
\label{sec:four:marked-absorber}

Theorem~\ref{thm:new:marked-relative-absorber} is the marked counterpart of
Theorem~\ref{thm:new:ordinary-relative-absorber}, and its proof follows the
same chain of five graphs and four transformers, keeping directions and types.
The bound $M$ is again chosen before $f$, so that
Section~\ref{sec:completion:proof} can reserve absorbers for all terminal
remainders one after another. Hypothesis
\ref{item:marked-relative-absorber:vertex-neighborhoods} supplies new rim vertices and
hubs. Hypothesis \ref{item:marked-relative-absorber:common} supplies, through
Claim~\ref{clm:marked:balanced-common-neighbourhoods} of the proof and
Theorem~\ref{thm:simp:profile-finite-cleanup}, the two cycle factors at a pair
of hubs that move spokes from one hub to the other.

For\phantomsection\label{gls:marked-wheel-absorbers} typed extended graphs $A,L$ with common ambient rim and hub sets
and the same permutation $\pi$ on the ambient rim set, $A$ is a \emph{marked $c$-wheel absorber}
for $L$ if $E_{\rm phys}(A)\cap E_{\rm phys}(L)=\varnothing$,
$E(A[V(L)])=\varnothing$ and both $A$ and $A\cup L$ have physical-edge
decompositions into marked $c$-wheels. Similarly, for vertex-disjoint typed extended graphs $L_1,L_2$ with
common ambient rim and hub sets and the same permutation, a typed extended graph
$T$ with these ambient sets and this permutation is a \emph{marked $c$-wheel
transformer} for $L_1,L_2$ if $E_{\rm phys}(T)\cap E_{\rm phys}(L_1\cup L_2)=\varnothing$
and both $L_1\cup T$ and $L_2\cup T$ have physical-edge decompositions into
marked $c$-wheels.

\paragraph{Common typed neighborhoods.}

Let\phantomsection\label{gls:common-typed-neighborhoods-and-restricted-cycle-path-families} $V,U$ be disjoint, let $\pi$ be a permutation of $V$, let $c\ge8$ and $b\ge1$ be integers,
and let $\mathcal Q=(R^0,R^K,H^0,H^K)$ be a physically injective typed extended graph
on $(V,U,\pi)$.
Let $P$ be a graph on $V$
containing all physical rim images of $\mathcal Q$, and let $\mathcal C^K_{c,b}(P;V)$
be the family of Section~\ref{subsec:loads:marked-local}.
Thus $\mathcal C^K_{c,b}(P;V)$ consists of the $(b,\pi)$-separated typed
directed $c$-cycles on $V$ with exactly one type-$K$ arc, all physical images in $E(P)$
and $c$ distinct physical edges.

Let $u,u'\in U$ be distinct and let
$\kappa=(\kappa_v:v\in V)\in\{0,1\}^V$ be fixed. Let
\begin{equation*}
 A_0:=N_{H^K}(u)\cap N_{H^K}(u'),\qquad
 B_0:=\{v\in N_{H^0}(u)\cap N_{H^0}(u'):\kappa_v=1\}.
\end{equation*}
The array $\kappa$ selects the common type-$0$ spoke neighbors included in $B_0$, while $A_0$ contains all common type-$K$ spoke neighbors. If a marked $c$-cycle is the rim of a wheel at $u$ and of a wheel at $u'$, the head of its marked arc is a common type-$K$ spoke neighbor and its other $c-1$ vertices are common type-$0$ spoke neighbors. Thus, among the vertices covered by a factor of such cycles, there are $c-1$ common type-$0$ spoke neighbors for each common type-$K$ spoke neighbor. In Section~\ref{sec:completion:proof} the common type-$0$ spoke
neighborhood is about $c-1$ times too large for this ratio, and $\kappa$ thins
it out. Claim~\ref{clm:marked:balanced-common-neighbourhoods} adjusts $A_0,B_0$
to sets $A,B_1$ with $|B_1|=(c-1)|A|$ that contain prescribed vertices of the
corresponding types, possibly with $\kappa_v=0$.

Let\phantomsection\label{gls:common-typed-neighborhoods-and-restricted-cycle-path-families:loads} $\phi:\mathcal C^K_{c,b}(P;V)\to\mathbb R_{\ge0}$.
We define, for every $(v,j)\in V\times\{0,K\}$,
\begin{equation}
 Z_{v,j}:=\sum_{\substack{C\in\mathcal C^K_{c,b}(P;V)\\v\in V(C),\ t_C(v)=j}}
 \phi(C)\prod_{e\in E(C)}\ind_{\{e\in R^{\operatorname{type}(e)}\}}
 \prod_{x\in V(C)\setminus\{v\}}
 \begin{cases}\ind_{\{x\in A_0\}},&t_C(x)=K,\\
 \ind_{\{x\in B_0\}},&t_C(x)=0.\end{cases}
 \label{eq:loads:common-marked}
\end{equation}
We write $Z_{v,j}(\mathcal Q;\kappa,\phi)$ when these arguments need
to be specified. The arc indicators record whether each auxiliary arc $e$, with
its prescribed direction and type, belongs to $R^{\operatorname{type}(e)}$.
The sum $Z_{v,0}$ omits the indicator of $v\in B_0$, that is, of $vu,vu'\in H^0$
and $\kappa_v=1$, whereas $Z_{v,K}$ omits the indicator of $v\in A_0$, that is,
of $vu,vu'\in H^K$. When $v\in B_0$ for $j=0$, or $v\in A_0$
for $j=K$, the sum $Z_{v,j}$ is the total $\phi$-weight of the common
marked cycles through $v$ whose marked head lies in $A_0$ and whose
other vertices lie in $B_0$. Claim~\ref{clm:marked:balanced-common-neighbourhoods} also uses these sums at
prescribed vertices outside $B_0$.

For\phantomsection\label{gls:common-typed-neighborhoods-and-restricted-cycle-path-families:families} $A\subseteq N_{H^K}(u)\cap N_{H^K}(u')$ and
$B\subseteq N_{H^0}(u)\cap N_{H^0}(u')$, let
\begin{equation*}
\mathcal C^{A,B}(u,u'):=\{C\in\mathcal C(u,u'):y_C\in A,\ V(C)\setminus\{y_C\}\subseteq B\},
\end{equation*}
where $\mathcal C(u,u')$ is the family of common marked cycles of
Definition~\ref{def:marked:common-paths}, with separation $(b,\pi)$.
Unlike in $\mathcal C^A(u)$ of Section~\ref{subsec:loads:marked-local}, the set $A$ here
restricts only the marked head. As $P$ contains all physical rim images of $\mathcal Q$,
these cycles belong to $\mathcal C^K_{c,b}(P;V)$.
Let $\mathcal F_j^{A,B}(v,v';u,u')$ consist of the tuples
$\mathbf z=(z_1,\ldots,z_{c-1})\in\mathcal F_j(v,v';u,u')$ from
the same definition, also with separation $(b,\pi)$, for which each entry $z_i$
lies in $A$ if $t_{C_j(v,\mathbf z)}(z_i)=K$ and in $B$ otherwise.
Only the tuple entries are restricted by $A$ and $B$. The roots $v,v'$
need not lie in $A$ for $j=K$ or in $B$ for $j=0$, and membership does
not require any of the four type-$j$ spokes from $\{v,v'\}$ to $\{u,u'\}$.

\Needspace{8\baselineskip}
\begin{definition}[Common marked cycle estimates]\label{gls:common-marked-cycle-estimates}
Let $c\ge8$ and $b\ge1$ be integers, and let $q>0$, $\eta_0\ge0$,
$\beta>0$ and $B_{\omega}>1$. Let $V,U$ be disjoint finite sets with $|V|=n$, let
$P$ be a graph on $V$, let $\pi$ be a permutation of $V$, and let
$\mathcal Q=(R^0,R^K,H^0,H^K)$ be a physically injective typed extended graph
on $(V,U,\pi)$ with physical rim images in $P$. Let $u,u'\in U$ be distinct and let $\kappa\in\{0,1\}^V$ be fixed.
Let $A_0,B_0$, $\mathcal C^K_{c,b}(P;V)$, $\mathcal C^{A_0,B_0}(u,u')$ and
$\mathcal F_j^{A_0,B_0}(v,v';u,u')$ be as defined above.
The class-size estimates are
\begin{equation}
  |A_0|=qn\pm\eta_0 n,\qquad |B_0|=(c-1)qn\pm\eta_0 n.
 \label{eq:common:class-size-input}
\end{equation}

For $\phi:\mathcal C^K_{c,b}(P;V)\to\mathbb R_{\ge0}$, we define
$Z_{v,j}$ by \eqref{eq:loads:common-marked}. The weight and count estimates are
\begin{equation}
\begin{gathered}
B_{\omega}^{-1}n^{1-c}\le\phi(C)\le B_{\omega}n^{1-c}\quad(C\in\mathcal C^K_{c,b}(P;V)),\qquad
Z_{v,j}=1\pm \eta_0\quad(v\in V,\ j\in\{0,K\}),\\
|\mathcal C^{A_0,B_0}(u,u')|\ge\beta n^c,\qquad
|\mathcal F_j^{A_0,B_0}(v,v';u,u')|\ge\beta n^{c-1}
\quad(v\ne v'\in V,\ j\in\{0,K\}).
\end{gathered}
\label{eq:common:weight-count-input}
\end{equation}

We say that $(\kappa,\phi)$ satisfies the common marked cycle estimates
on $\mathcal Q$ at $u,u'$ relative to $(P,\pi)$ with parameters
$(c,b,q,\eta_0,\beta,B_{\omega})$ if these two displayed conditions hold.

For\phantomsection\label{gls:common-marked-cycle-estimates:all-pairs} $q_*>0$, we say that $\mathcal Q$ has \emph{common marked cycle estimates for
all pairs of hubs}, relative to $(P,\pi)$ with parameters
$(c,b,q_*,\eta_0,\beta,B_{\omega})$, if for every pair of distinct hubs
$u,u'\in U$ there are a density $q_{u,u'}\ge q_*$, a weighting
$\phi_{u,u'}:\mathcal C^K_{c,b}(P;V)\to\mathbb R_{\ge0}$ and an array
$\kappa^{u,u'}\in\{0,1\}^V$ for which $(\kappa^{u,u'},\phi_{u,u'})$
satisfies the common marked cycle estimates on $\mathcal Q$ at $u,u'$ relative
to $(P,\pi)$ with parameters $(c,b,q_{u,u'},\eta_0,\beta,B_{\omega})$.
\end{definition}

\begin{theorem}[Bounded marked wheel absorbers]
\label{thm:new:marked-relative-absorber}
Let $c\ge8$ be an integer and let
$\nu,p_*,\beta>0$ and $B_{\omega}>1$.
There exist $\eta_0,\epsilon_{\rm abs}>0$ such that, for every
integer $d\ge2$ and every integer $m_0\ge0$, there is $M\in\mathbb N$
with the following property. For every integer $f\ge0$ there is
$n_0\in\mathbb N$ such that the following holds for $n\ge n_0$.

Let $V,U$ be disjoint finite sets, let $\pi$ be a permutation of $V$, and let
$\mathcal Q=(R^0,R^K,H^0,H^K)$ be a physically injective typed
extended graph on $(V,U,\pi)$ with physical rim images in a graph $P$ on $V$.
Suppose $|V|=n$ and
$\operatorname{dist}_\pi(x,y)>3d$ for all $x\to y\in E(R^0)\cup E(R^K)$. Assume the following.
\begin{enumerate}[label=\textup{(\roman*)}]
\item\label{item:marked-relative-absorber:vertex-neighborhoods}
\emph{Vertex neighborhoods.} For every $j\in\{0,K\}$ and $J\subseteq U$ with $|J|\le2$,
\begin{equation}
 |B_R\cap N_{H^j}(J)|\ge\nu n
 \label{eq:marked:absorber-vertex-input}
\end{equation}
for each of the following sets $B_R$:
\begin{equation}
\begin{array}{c|l}
 B_R&\text{parameters}\\\hline
 V&\\
 N_{R^\tau}^{e}(x)&x\in V,\ \tau\in\{0,K\},\ e\in\{+,-\}\\
 N_{R^0}^+(x)\cap N_{R^0}^+(y)&x,y\in V,\ x\ne y\\
 N_{R^\tau}^-(x)\cap N_{R^\tau}^-(y)&x,y\in V,\ x\ne y,\ \tau\in\{0,K\}\\
 N_{R^0}^+(x)\cap N_{R^0}^-(y)&x,y\in V,\ x\ne y
\end{array}
\label{eq:marked:absorber-row-patterns}
\end{equation}
\emph{Hub neighborhoods.} For all disjoint $S_0,S_K\subseteq V$ with $(3d,\pi)$-separated union,
\begin{equation}
 |U\cap N_{H^0}(S_0)\cap N_{H^K}(S_K)|\ge\nu n
 \label{eq:marked:absorber-hub-input}
\end{equation}
if $|S_0|+|S_K|\ge1$ and either
$|S_0|\le c+5$, $|S_K|\le1$, or
$|S_0|\le c+4$, $|S_K|\le2$.
\item\label{item:marked-relative-absorber:common}
$\mathcal Q$ has common marked cycle estimates for all pairs of hubs,
relative to $(P,\pi)$ with parameters
$(c,3d,p_*^2,\eta_0,\beta,B_{\omega})$.
\end{enumerate}

Let $L\subseteq\mathcal Q$ be marked $c$-wheel-divisible with $|V(L)|\le m_0$.
Let $I_V\subseteq V$ and $I_U\subseteq U$ satisfy
$|I_V|,|I_U|\le\epsilon_{\rm abs}n$. Let
$I_0\subseteq V\mathbin{\dot\cup} U$ and let $F_0$ be a
physical edge set with $|I_0|+|F_0|\le f$.

Then $L$ has a marked $c$-wheel absorber $A_L\subseteq\mathcal Q$.
Writing $N_L:=V(A_L)\setminus V(L)$, we have
\begin{equation*}
 |N_L|\le M,\quad N_L\cap(I_V\cup I_U\cup I_0)=\varnothing,\quad
 E_{\rm phys}(A_L)\cap F_0=\varnothing,\quad E(A_L[V(L)])=\varnothing.
\end{equation*}
The set $N_L\cap V$ is $(3d,\pi)$-separated and is
$(3d,\pi)$-separated from $V(L)\cap V$.
\end{theorem}
In Theorem~\ref{thm:new:marked-relative-absorber}, a type-$K$ rim arc $x\to y$ of $L$ represents the edge
$\{x,\pi(y)\}$ of $P$, even when $\pi(y)\notin V(L)\cap V$.

\begin{proof}[Proof of Theorem~\ref{thm:new:marked-relative-absorber}]
\startlocalclaims
As in Section~\ref{sec:new:ordinary-relative-absorber}, we construct five
bounded graphs linked by the four homomorphisms \eqref{eq:marked:four-maps},
embed them in $\mathcal Q$, obtain a transformer for each map from
Claim~\ref{clm:marked:close-root-transformer}, and assemble the absorber. Each transformer uses two cycle factors at each hub of the source of its map and of the wheels added to that source in Step~1 of the proof of Claim~\ref{clm:marked:close-root-transformer}. Both factors lie in the common spoke neighborhood of the hub and its image. One covers a new set of rim
vertices, and the other covers this set together with the vertices of the
paths chosen in Step~2 for the spokes at that hub. The first claim chooses
common marked and unmarked spoke neighbors in the exact ratio required for
these factors. On the resulting classes, each vertex receives total weight close to one
from the two hubs' common marked cycles contained in these classes, and every set
of one chosen marked and $c-1$ chosen unmarked spoke neighbors has many paired
absorbers, which
Lemma~\ref{lem:local:marked-hub-absorbers} at an auxiliary hub obtains from the
counts in Definition~\ref{gls:common-marked-cycle-estimates}. For distinct
$u,u'\in U$, fix the density $q_{u,u'}$, the weighting $\phi_{u,u'}$ and the
array $\kappa^{u,u'}$ given by \ref{item:marked-relative-absorber:common}.
\begin{localclaim}\label{clm:marked:balanced-common-neighbourhoods}
Let $q_*:=p_*^2$. There is $a>0$ such that, for every $\eta>0$,
there are $\epsilon_{\rm bal},\eta_{\rm com}>0$ such that, for every
fixed pair of integers $d\ge2$, $\sigma\ge0$, the following holds for all
sufficiently large $n$.
Let $\mathcal Q=(R^0,R^K,H^0,H^K)$ be a physically injective typed
extended graph on $(V,U,\pi)$ with $|V|=n$ and physical rim images in $P$.
Suppose $(\kappa,\phi)$ satisfies the common marked cycle estimates
at distinct $u,u'\in U$, relative to $(P,\pi)$, with parameters
$(c,3d,q,\eta_{\rm com},\beta,B_{\omega})$ and $q\ge q_*$.
Let $I\subseteq V$ have $|I|\le\epsilon_{\rm bal}n$.
Let $Z\subseteq V\setminus I$ satisfy $|Z|\le\sigma$, and let
$Z_j:=\{z\in Z:zu,zu'\in E(H^j)\}$.
Assume $Z=Z_0\mathbin{\dot\cup}Z_K$.
Then there are disjoint sets $A,B_1\subseteq V\setminus I$ with
\begin{equation*}
 Z_K\subseteq A\subseteq N_{H^K}(u)\cap N_{H^K}(u'),\qquad
 Z_0\subseteq B_1\subseteq N_{H^0}(u)\cap N_{H^0}(u'),
\end{equation*}
\begin{equation*}
|B_1|=(c-1)|A|,\qquad |A|\ge an.
\end{equation*}
These sets satisfy
\begin{equation*}
 \sum_{\substack{C\in\mathcal C^{A,B_1}(u,u')\\v\in V(C)}}\phi(C)=1\pm \eta\quad(v\in A\cup B_1),\qquad
 |\mathcal A_{\mathcal C^{A,B_1}(u,u')}(X)|\ge an^{c^2}
 \quad(X\in\mathcal R_{c-1}(A,B_1)).
\end{equation*}
Here $X$ consists of one vertex of $A$ and $c-1$ vertices of $B_1$, and $\mathcal A_{\mathcal C^{A,B_1}(u,u')}(X)$ is the family of paired absorbers of~\eqref{eq:paired-absorbers:two-classes} for these classes.
\end{localclaim}
\begin{proof}
Let $a_{\rm pair}$ be the constant $a$ of
Lemma~\ref{lem:local:marked-hub-absorbers} with $\beta/2$
playing the role of $\beta$, and set $a:=\min\{q_*/2,a_{\rm pair}\}$. Given
$\eta>0$, set
\begin{equation*}
 \eta_{\rm com}:=\frac{\min\{\eta,\beta,q_*\}}{16c^3B_{\omega}},\qquad
 \epsilon_{\rm bal}:=\eta_{\rm com}.
\end{equation*}
With $b=3d$ and $A_0,B_0$ as in
Definition~\ref{gls:common-marked-cycle-estimates}, define
\begin{equation*}
 \widetilde A:=A_0\setminus I,\qquad
 k:=\lfloor(q-\eta_{\rm com}-\epsilon_{\rm bal})n\rfloor.
\end{equation*}
We have $Z_K\subseteq\widetilde A$, since
$Z_K=Z\cap A_0$ and $Z\cap I=\varnothing$.
By \eqref{eq:common:class-size-input} and $|I|\le\epsilon_{\rm bal}n$, we have
$|\widetilde A|\ge k$ and
$|B_0\setminus I|\ge(c-1)qn-(\eta_{\rm com}+\epsilon_{\rm bal})n\ge(c-1)k$.
As $q\ge q_*\ge8\eta_{\rm com}$, we have $k\ge q_*n/2\ge\sigma$ for
sufficiently large $n$. Since $|Z|\le\sigma$, we can choose $A$ with
$Z_K\subseteq A\subseteq\widetilde A$ and $|A|=k$, and let $B_1$ consist of
$Z_0$ and $(c-1)k-|Z_0|$ vertices of $(B_0\setminus I)\setminus Z_0$.
As $A\subseteq A_0$ and $B_1\setminus B_0\subseteq Z_0$, the number
$\ell_{\rm ch}:=|A\triangle A_0|+|B_1\triangle B_0|$ satisfies
\begin{equation*}
 \ell_{\rm ch}=(|A_0|-k)+\bigl(|B_0|-(c-1)k\bigr)+2|B_1\setminus B_0|
 \le\bigl((c+2)\eta_{\rm com}+c\epsilon_{\rm bal}\bigr)n+c+2\sigma
\end{equation*}
by \eqref{eq:common:class-size-input}.
Thus $A,B_1\subseteq V\setminus I$ satisfy the required containments,
$|B_1|=(c-1)|A|$ and $|A|=k\ge an$. They are
disjoint, as $A\subseteq N_{H^K}(u)$, $B_1\subseteq N_{H^0}(u)$ and
$H^0\mathbin{\dot\cup} H^K$ is simple.

Let $\widetilde Z_{v,j}$ be the sum \eqref{eq:loads:common-marked}
with $A$ and $B_1$ in place of $A_0$ and $B_0$.
The indicator for the prescribed vertex $v$ remains omitted.
Passing from $Z_{v,j}$ to $\widetilde Z_{v,j}$ changes the product of a cycle $C$
only if a vertex of $C$ other than $v$ belongs to
$(A\triangle A_0)\cup(B_1\triangle B_0)$.
Thus, with $C_{\rm chg}:=c^2B_{\omega}$,
\begin{equation*}
\begin{aligned}
 |\widetilde Z_{v,j}-Z_{v,j}|&\le C_{\rm chg}\ell_{\rm ch}/n &&(v\in V,\ j\in\{0,K\}),\\
 |\mathcal C^{A,B_1}(u,u')|&\ge\beta n^c-C_{\rm chg}\ell_{\rm ch}n^{c-1},\\
 |\mathcal F_j^{A,B_1}(v,v';u,u')|&\ge\beta n^{c-1}-C_{\rm chg}\ell_{\rm ch}n^{c-2}
                         &&(v\ne v',\ j\in\{0,K\}).
\end{aligned}
\end{equation*}
Indeed, at most $c(c-1)n^{c-2}$ members of $\mathcal C^K_{c,3d}(P;V)$ pass through two
given vertices and at most $cn^{c-1}$ through one, each has weight at most
$B_{\omega}n^{1-c}$, and at most $(c-1)n^{c-2}$ tuples have a given entry.
Since $C_{\rm chg}\bigl((c+2)\eta_{\rm com}+c\epsilon_{\rm bal}\bigr)
\le3c^3B_{\omega}\eta_{\rm com}\le3\min\{\eta,\beta\}/16$, for sufficiently
large $n$ we have $\eta_{\rm com}+C_{\rm chg}\ell_{\rm ch}/n\le\eta$ and
$C_{\rm chg}\ell_{\rm ch}/n\le\beta/2$.
Set
$\psi:=\phi|_{\mathcal C^{A,B_1}(u,u')}$. The sum of $\psi(C)$ over $C\in\mathcal C^{A,B_1}(u,u')$ containing $v$
equals $\widetilde Z_{v,K}$ for $v\in A$ and $\widetilde Z_{v,0}$
for $v\in B_1$, including $v\in Z_0$ with $\kappa_v=0$.

Let $\mathcal Q_*$ have the same rim digraphs as $\mathcal Q$ and
a single hub $w_*$, with type-$K$ spokes to $A$ and type-$0$ spokes
to $B_1$. It is physically injective and uses the same permutation
$\pi$ and separation distance $3d$.
The cycles at $w_*$ are therefore exactly the members of $\mathcal C^{A,B_1}(u,u')$. In both path families, only the tuple entries are restricted by $A$ and $B_1$, and the
root spokes are not required, so the one-hub path tuples are exactly
$\mathcal F_j^{A,B_1}(v,v';u,u')$.
Lemma~\ref{lem:local:marked-hub-absorbers} applies to $\mathcal Q_*$ at $w_*$,
so $|\mathcal A_{\mathcal C^{A,B_1}(u,u')}(X)|\ge a_{\rm pair}n^{c^2}\ge an^{c^2}$ for every
$X\in\mathcal R_{c-1}(A,B_1)$.
\end{proof}

\paragraph{Constants and size bounds.}
Let $a$ be the constant of
Claim~\ref{clm:marked:balanced-common-neighbourhoods}. The claim remains true
when $a$ decreases, so we take $a\le1$. Set $J_c:=c!$, which bounds the number
of directed marked $c$-cycles on any given vertex set. Let $\eta_{\rm cl}$ be
the constant $\eta$ of Theorem~\ref{thm:simp:profile-finite-cleanup} with $2$,
$(1,c-1)$, $J_c$, $\mathcal T^{\rm all}_{(1,c-1)}$, $a$ and $B_{\omega}a^{1-c}$
playing the roles of $s$, $(a_1,a_2)$, $J$, $\mathcal T$, $a$ and $B$. Here
$\mathcal T^{\rm all}_{(1,c-1)}$ is the template family of
Section~\ref{gls:all-absorber-templates}, which depends only on $c$. Let
$\epsilon_{\rm bal}$ and $\eta_{\rm com}$ be the constants of
Claim~\ref{clm:marked:balanced-common-neighbourhoods} with $\eta_{\rm cl}$ playing
the role of $\eta$, and set $\eta_0:=\eta_{\rm com}$ and
$\epsilon_{\rm abs}:=\min\{\epsilon_{\rm bal},\nu/4\}$.

Now fix $d,m_0$, set $r_0:=10(c+1)(m_0+1)^2$ and $r_1:=(c+1)r_0$, and let
$t_{\rm cl}$ be the integer $t$ of
Theorem~\ref{thm:simp:profile-finite-cleanup} with the parameters of
$\eta_{\rm cl}$ and with $r_1$ playing the role of its parameter $q$. Set
$K_{\rm tr}:=100cr_1^2+ct_{\rm cl}r_1$ and $M:=5r_0+4K_{\rm tr}$.
For the given $f$, define $b_{\rm ex}:=f+(6d+1)(m_0+M)+4(m_0+M)^2$ and
$F_{\rm cl}:=3b_{\rm ex}+4M^2+(6d+1)M$. Let $k_0$ be given by
Theorem~\ref{thm:simp:profile-finite-cleanup} for the parameters of
$t_{\rm cl}$, with $F_{\rm cl}$ and $6d$ playing the roles of its parameters
$F_0$ and $\Delta_{\rm forb}$, and let $n_0$ be so large that every
$n\ge n_0$ satisfies $\nu n/4\ge5b_{\rm ex}+(6d+1)M+8M^2$ and $an\ge k_0$
and exceeds the threshold of
Claim~\ref{clm:marked:balanced-common-neighbourhoods} for this $d$, with
$\eta_{\rm cl}$ and $(c-1)r_1$ playing the roles of $\eta$ and $\sigma$.

\paragraph{Five graphs and four homomorphisms.}
For the marked $c$-wheel-divisible typed extended subgraph $L\subseteq\mathcal Q$
with $|V(L)|\le m_0$, we first consider its auxiliary arcs, spokes and their types.
We carry out the following finite construction
before choosing images for its new vertices in $\mathcal Q$.
As in Section~\ref{sec:new:ordinary-relative-absorber}, we use the attachments
and expansions of~\cite[Section~8]{BKLO2016} and~\cite[Section~6]{BKLOT2017},
keeping directions and edge types.
Write $a_0,a_K$ for the numbers of unmarked
and marked auxiliary arcs of $L$, and $b_0,b_K$
for the numbers of type-$0$ and type-$K$ spokes of $L$.
The divisibility identities imply $a_K=b_K$ and $a_0=b_0=(c-1)b_K$.
We take $b_K$ vertex-disjoint marked $c$-wheels on new vertices,
with the prescribed arc directions and arc and spoke types,
and denote their union by $J$.
It has exactly these four edge counts.

Let $\mathcal G$ have a directed rim graph and
spokes joining its rim vertices to a disjoint set of hubs, with all
arcs and spokes assigned types $0$ or $K$. At this stage a marked
wheel consists only of its auxiliary cycle and spokes with the
specified types. Physical images are assigned when it is embedded
in $\mathcal Q$.
We attach such a new marked $c$-wheel at the rim endpoint of each spoke and at
the tail of each arc of $\mathcal G$, otherwise using new vertices.
For a spoke $e=xu$, the spoke at $x$ in the attached wheel
has type $\operatorname{type}(e)$.
For an auxiliary arc $e=x\to y$, the attached wheel has a
distinguished rim arc with tail $x$ and type $\operatorname{type}(e)$,
and its spoke at $x$ has type $0$.
We denote the resulting graph by $\mathcal G_{\rm att}$.
The expansion of an auxiliary arc $x\to y$ uses a new marked
$c$-wheel with a distinguished arc $x'\to y'$ of the same type,
replacing these two arcs by $x\to y'$ and $x'\to y$, with that type.
For a spoke $xu$, the expansion uses a distinguished spoke $x'u'$
of the same type in a new wheel, replacing $xu,x'u'$ by $xu',x'u$.
For each kind and type of distinguished edge, fix the positions of the marks relative to that edge and use this choice in all corresponding attachment and expansion wheels. For a distinguished type-$0$ spoke, mark the second arc of the directed path obtained from the rim by deleting the rim endpoint of that spoke. For a distinguished type-$0$ arc $x'\to y'$, mark the second arc of the directed path from $y'$ to $x'$.
Write $\mathcal G_{\rm exp}$ for the graph obtained by expanding
every edge in this way. These operations preserve all divisibility
identities at the old and new vertices.
Identifying $x$ with $x'$ gives a part-, direction- and type-preserving, edge-bijective homomorphism
$\mathcal G_{\rm exp}\to \mathcal G_{\rm att}$.

We take vertex-disjoint formal copies $L',J'$ and form their
expansions. Let $\Gamma_0$ be the formal directed multigraph with rim vertex
$v_0$, hub $u_0$, $a_0$ loops of type $0$, $a_K$ loops of type $K$,
and $b_0,b_K$ parallel spokes of types $0,K$, respectively.
Loops occur only here and in the proof of Theorem~\ref{thm:new:ordinary-relative-absorber} (Section~\ref{subsec:notation:graphs}).
We expand each edge occurrence of $\Gamma_0$ using a separate new
wheel, and call the resulting graph $\Gamma$.
Every original edge occurrence is deleted in the expansion, so
$\Gamma$ has no loops or repeated same-type edges. The identities for $a_0,a_K,b_0,b_K$ verify marked $c$-wheel divisibility at $v_0,u_0$. At every other vertex the expansion preserves the indegrees and outdegrees of each arc type and the degrees of each spoke type from its added wheel.

For each of $L'$ and $J'$, match its edge occurrences bijectively to those of
$\Gamma_0$ of the same kind and type. Mapping the original rim vertices to
$v_0$, the original hubs to $u_0$ and the new vertices of each expansion wheel
to the corresponding vertices of the matched expansion wheel gives the two maps
to $\Gamma$. With the maps $L'_{\rm exp}\to L_{\rm att}$ and
$J'_{\rm exp}\to J_{\rm att}$ obtained from those above through the copy
isomorphisms $L'\to L$ and $J'\to J$, these are the four homomorphisms
\begin{equation}
 L_{\rm att}\longleftarrow L'_{\rm exp}
 \longrightarrow\Gamma
 \longleftarrow J'_{\rm exp}
 \longrightarrow J_{\rm att}.
 \label{eq:marked:four-maps}
\end{equation}
The four maps are part-, direction- and type-preserving and edge-bijective.
The five graphs have pairwise disjoint vertex sets. Only
$L_{\rm att}$ contains $L$.
As the spokes of $L$ form a simple graph, $cb_K=b_0+b_K\le m_0^2$. So $L$ and
$J$ have $2cb_K\le2m_0^2$ edges each, $J$ has $(c+1)b_K\le2m_0^2$ vertices, and
each attachment or expansion adds at most $c+1$ new vertices per edge
occurrence. Hence each of the five graphs has at most
$2+m_0+2(c+2)m_0^2\le r_0$ vertices.

\paragraph{The size of a transformer.}
The source and the target of each of the four maps are among the five graphs, so they
have at most $r_0$ vertices.
In each transformer, Step~1 of the proof of
Claim~\ref{clm:marked:close-root-transformer} adds at most $r_0$ wheels with at
most $cr_0$ new vertices on either side, so $r_1$ bounds the
orders of the graphs $\Lambda,\Lambda'$ of that step. For each hub of $\Lambda$,
we will apply Theorem~\ref{thm:simp:profile-finite-cleanup}
once to construct a pair of cycle factors. Thus each transformer
requires at most $r_1$ such applications. Since the spoke graph is simple, at most $r_1$ spokes are incident with each
hub, and they require paths with $c-1$ new rim vertices each. Their union
therefore has at most $(c-1)r_1$ vertices, and its order divided by $c$ is at
most $r_1$.
For each hub, the theorem supplies $ct_{\rm cl}$ new vertices for its two factors. Each of $\Lambda,\Lambda'$
has at most $2r_1^2$ typed edges. The paths $P_e$ in Step~2 and
the paths joining the pairs of attachment vertices in Step~3 number at most $6r_1^2$,
each with at most $c$ new vertices, and use at most $2r_1^2$ new hubs.
Including the wheels added in Step~1, $100cr_1^2$ bounds the number
of new vertices used for these paths, hubs and wheels. There are at most $r_1$
pairs of cycle factors, each using $ct_{\rm cl}$ further vertices.
Thus $K_{\rm tr}$ bounds the number of new vertices in one transformer.

\paragraph{Choices of rim vertices and hubs.}
Each greedy choice of a new rim vertex in
Claim~\ref{clm:marked:close-root-transformer} and in the embedding of the five
graphs has at most two prescribed spokes of the same type. Its prescribed rim neighborhood is one of the sets
$B_R$ in \eqref{eq:marked:absorber-row-patterns}. Thus
\eqref{eq:marked:absorber-vertex-input} gives at least $\nu n$
choices. The two prescribed rim edges in each two-neighbor intersection are
distinct. In particular, when $z\in N^-_{R^K}(x)\cap N^-_{R^K}(y)$, the
arcs $z\to x$ and $z\to y$ represent $\{z,\pi(x)\}$ and $\{z,\pi(y)\}$,
which are distinct since $x\ne y$ and $\pi$ is injective.

For each new hub, the numbers of prescribed type-$0$ and type-$K$
spoke neighbors are, respectively, at most $c+5$ and $1$, or at most
$c+4$ and $2$, as verified below. These rim vertices are
$(3d,\pi)$-separated. Equation
\eqref{eq:marked:absorber-hub-input} gives at least $\nu n$
choices whenever there is a prescribed spoke. Without any
prescription all of $U$ is available, and
\eqref{eq:marked:absorber-hub-input} with $S_0=\{x\}$ and $S_K=\varnothing$, for
any $x\in V$, gives $|U|\ge|U\cap N_{H^0}(x)|\ge\nu n$.
For $S\subseteq V$, let $N_{\pi,3d}[S]$ consist of the rim vertices at
$\pi$-distance at most $3d$ from some vertex of $S$. Then
$|N_{\pi,3d}[S]|\le(6d+1)|S|$.
Each forbidden physical edge excludes at most four candidates in
a choice of a rim vertex, or at most one candidate in a hub choice.
In each choice below, at most $b_{\rm ex}$ vertices and $b_{\rm ex}$ physical
edges are excluded in advance, at most $M$ vertices have been used, and the at
most $2M^2$ physical edges already used have endpoints among these vertices and
the successors of their rim vertices. As $\epsilon_{\rm abs}\le\nu/4$, a choice of a
rim vertex therefore loses at most $\nu n/4+b_{\rm ex}+(6d+1)M+4(b_{\rm ex}+2M^2)$
candidates to $I_V$, the excluded vertices, the separation and the forbidden
physical edges, and a hub choice at most $\nu n/4+2b_{\rm ex}+M+2M^2$. As
$\nu n/4\ge5b_{\rm ex}+(6d+1)M+8M^2$, at least $\nu n/2$ candidates remain.
When two alternative wheels contain the same path, they use its
already chosen edges and types.

\paragraph{Transformers for the four maps.}
Before each application of the next claim, fix
$X_{\rm ex}\subseteq V\mathbin{\dot\cup} U$ and a set $F_{\rm ex}$ of
physical edges, with
$I_0\subseteq X_{\rm ex}$, $F_0\subseteq F_{\rm ex}$ and $|X_{\rm ex}|+|F_{\rm ex}|\le b_{\rm ex}$. The
set $X_{\rm ex}$ may contain vertices of the graphs $L_1,L_2$ of the claim. Only new vertices
must avoid it. The claim is applied to the four maps one after another, and
$b_{\rm ex}$ bounds the growing exclusions for all of them.
\begin{localclaim}\label{clm:marked:close-root-transformer}
Let $L_1,L_2\subseteq\mathcal Q$ be vertex-disjoint typed extended graphs,
with $|V(L_i)|\le r_0$ for $i=1,2$.
Suppose their sets of rim vertices are $(3d,\pi)$-separated from one another,
and $\theta:L_1\to L_2$ is a part-, direction- and type-preserving,
edge-bijective homomorphism. If $L_1$ is marked $c$-wheel-divisible,
there is a transformer $T\subseteq\mathcal Q$ such that
$L_1\cup T$ and $L_2\cup T$ have marked $c$-wheel decompositions
and $E(T[V(L_1\cup L_2)])=\varnothing$. With
$N_T:=V(T)\setminus V(L_1\cup L_2)$, we have
\begin{equation*}
\begin{gathered}
 |N_T|\le K_{\rm tr},\qquad N_T\cap(I_V\cup I_U\cup X_{\rm ex})=\varnothing,\\
 E_{\rm phys}(T)\cap\bigl(F_{\rm ex}\cup E_{\rm phys}(L_1\cup L_2)\bigr)=\varnothing.
\end{gathered}
\end{equation*}
The set $N_T\cap V$ is $(3d,\pi)$-separated and is $(3d,\pi)$-separated
from $V(L_1\cup L_2)\cap V$.
\end{localclaim}
\begin{proof}
As in Section~\ref{sec:new:ordinary-relative-absorber}, for each edge $e$ of
the graph $\Lambda\supseteq L_1$ of Step~1 we build two wheels that contain $e$ and its image,
respectively, and share their new vertices (Step~2). Further pairs of wheels
through the rim vertices and their images cancel the remaining differences
there (Step~3), and two cycle factors at each hub $u$ move the spokes
from the paths chosen at $u$ to the image of $u$ (Steps~3 and~4). In the marked
setting, the pair assigned to a marked arc entering a rim vertex must close
with a marked arc into that vertex and avoid the endpoint at that vertex of the path built for the arc
in Step~2. If the arc is the only incoming arc at that vertex in $L_1$, this needs
the additional wheel of Step~1.

We use the bounds on the numbers of choices of rim vertices and hubs with the forbidden
sets $X_{\rm ex}$ and $F_{\rm ex}$. Each new vertex avoids all previously used
vertices, each new edge has a physical image distinct from the physical edges
already used, and each new rim vertex is chosen at $\pi$-distance greater than
$3d$ from every vertex of $V(L_1\cup L_2)\cap V$ and every earlier new rim
vertex.

\paragraph{Step 1: Additional wheels.}
Write $R_{L_1}$ for the rim graph of $L_1$, with its inherited types.
For each $v\in V(L_1)\cap V$ with
$(d_{R_{L_1}}^+(v),d_{R_{L_1}^K}^-(v))=(1,1)$, we add a new marked
$c$-wheel whose marked head is $v$ and a copy at $\theta(v)$,
using new vertices elsewhere. Without these wheels, Step~3 could not assign a
vertex to the only incoming arc of such a vertex, which is marked. They are
embedded like the attached wheels in the embedding of the five graphs below. Write $P_1,P_2$
for their unions on the two sides, and let $\Lambda:=L_1\cup P_1$ and $\Lambda':=L_2\cup P_2$. We extend $\theta$
to $\widehat\theta:\Lambda\to\Lambda'$ by matching corresponding
vertices of the additional wheels. The map remains edge-bijective
and preserves parts, directions and types. The graphs $\Lambda,\Lambda'$ are vertex-disjoint, and their
sets of rim vertices are separated from one another. At most $r_0$ wheels are added on each side, each with $c$ new vertices,
so each of $\Lambda,\Lambda'$ has at most $(c+1)r_0=r_1$ vertices.
Let $V_\Lambda:=V(\Lambda)\cap V$ and $U_\Lambda:=V(\Lambda)\cap U$,
and write $R_\Lambda,H_\Lambda$ for the rim and spoke graphs of
$\Lambda$, with their inherited types. Each wheel of $P_1$ meets $L_1$ only in
its marked head, so $\Lambda$ is marked $c$-wheel-divisible. For $v\in V_\Lambda$, let
\begin{equation*}
 s_v:=d_{R_\Lambda}^+(v)=d_{R_\Lambda}^-(v)=d_{H_\Lambda}(v),\qquad
 k_v:=d_{R_\Lambda^K}^-(v)=d_{H_\Lambda^K}(v).
\end{equation*}
The added wheels change each degree pair $(1,1)$ to $(2,2)$, and their new rim
vertices have degree pair $(1,0)$.
Isolated vertices of $\Lambda$ do not enter these degree calculations, but
every new vertex avoids them. We construct a transformer
for $\Lambda,\Lambda'$ and then return to $L_1,L_2$.

\paragraph{Step 2: Wheel pairs for the edges of $\Lambda$.}
For each auxiliary arc $e=v\to w$ of $\Lambda$, let
$P_e=(a_e,\ldots,b_e)$ be a directed path of length $c-3$ on new
vertices. We call the endpoints $a_e,b_e$ of each path $P_e$ in this
step its attachment vertices. The wheels $W_e,W'_e$ have a common new hub $h_e$ and
rim cycles with cyclic orders
\begin{equation*}
 (v,w,a_e,\ldots,b_e),\qquad
 (\widehat\theta(v),\widehat\theta(w),a_e,\ldots,b_e),
\end{equation*}
respectively. In particular, the two cycles share $P_e$.
In Step~3 we choose the hub $h_e$ once $P_e$ is embedded and the pairs of Step~3 at both endpoints of $e$ have been assigned.
If $e=v\to w$ has type $K$, then $v\to w$ is the unique marked rim arc
of $W_e$, and $\widehat\theta(v)\to\widehat\theta(w)$ is the unique
marked rim arc of $W'_e$. The marked spokes of $W_e$ and $W'_e$ are
$wh_e$ and $\widehat\theta(w)h_e$, respectively.
If $e$ has type $0$, we prescribe type $K$ on one arc
of $P_e$ with both endpoints outside $\{a_e,b_e\}$,
and on the spoke at its head in each wheel.
All remaining rim arcs and spokes in these wheels have type $0$.

For each spoke $e=vu$ of $\Lambda$, let
$P_e=(a_e,\ldots,b_e)$ be a directed path of length $c-2$ on new
vertices. The corresponding wheels $W_e,W'_e$ have hubs
$u,\widehat\theta(u)$ and rim cycles with cyclic orders
$(v,a_e,\ldots,b_e)$ and
$(\widehat\theta(v),a_e,\ldots,b_e)$, respectively.
For each $z\in V(P_e)$, the spokes $zu$ and $z\widehat\theta(u)$
have the same type.
If $e$ is marked, the arcs $b_e\to v$ and
$b_e\to\widehat\theta(v)$ are the marked rim arcs of $W_e$
and $W'_e$, respectively. Every vertex of $P_e$ has unmarked
spokes to both $u$ and $\widehat\theta(u)$.
If $e$ has type $0$, the arcs $v\to a_e$, $b_e\to v$, $\widehat\theta(v)\to a_e$ and $b_e\to\widehat\theta(v)$ have type $0$.
We prescribe type $K$ on one arc of $P_e$ whose head
lies outside $\{a_e,b_e\}$, and type $0$ on all other arcs of $P_e$.
The spokes from that head to $u$ and $\widehat\theta(u)$ have
type $K$, and those from the other path vertices have type $0$.
The paths $P_e$, over all arcs and spokes $e$ of $\Lambda$,
have pairwise disjoint vertex sets.

Figure~\ref{fig:marked:transformer-wheel-pairs} records the directions
and types in these four cases.
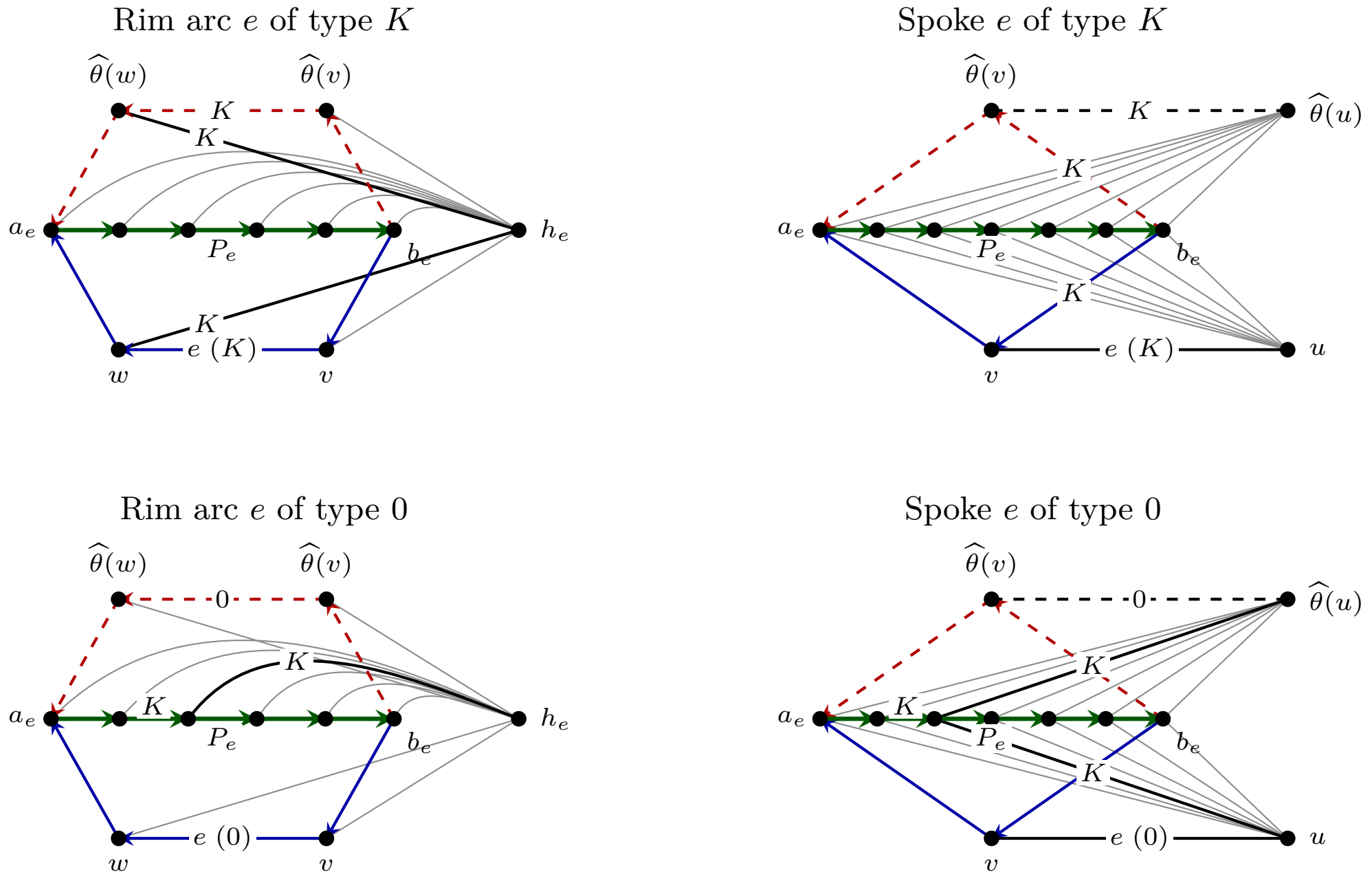
\begin{figure}[htbp]
\centering
\begin{tikzpicture}[x=1cm,y=1cm,font=\small,>=stealth,
 dot/.style={circle,fill=black,inner sep=1.5pt},
 first/.style={blue!65!black,thick},
 second/.style={red!70!black,thick,dashed},
 shared/.style={green!35!black,very thick},
 spoke/.style={black!45,thin},
 tag/.style={fill=white,inner sep=1pt,font=\scriptsize}]
\begin{scope}[shift={(0.0,-0.0)},font=\scriptsize]
\coordinate (p0) at (-1.6500,0);
\coordinate (p1) at (-0.9900,0);
\coordinate (p2) at (-0.3300,0);
\coordinate (p3) at (0.3300,0);
\coordinate (p4) at (0.9900,0);
\coordinate (p5) at (1.6500,0);
\coordinate (v) at (1,-1.15); \coordinate (w) at (-1,-1.15);
\coordinate (vp) at (1,1.15); \coordinate (wp) at (-1,1.15);
\coordinate (h) at (2.85,0);
\draw[spoke] (p0) to[out=45,in=155] (h);
\draw[spoke] (p1) to[out=49,in=157] (h);
\draw[spoke] (p2) to[out=53,in=159] (h);
\draw[spoke] (p3) to[out=57,in=161] (h);
\draw[spoke] (p4) to[out=61,in=163] (h);
\draw[spoke] (p5) to[out=65,in=165] (h);
\draw[spoke] (v)--(h);
\draw[spoke] (w)--(h);
\draw[spoke] (vp)--(h);
\draw[spoke] (wp)--(h);
\draw[black,thick] (w)--(h); \draw[black,thick] (wp)--(h);
\path (w)--(h) node[tag,pos=.22] {$K$}; \path (wp)--(h) node[tag,pos=.22] {$K$};
\draw[first,->] (v)--(w);
\draw[first,->] (w)--(p0);
\draw[first,->] (p5)--(v);
\draw[second,->] (vp)--(wp);
\draw[second,->] (wp)--(p0);
\draw[second,->] (p5)--(vp);
\node[dot,label=right:$h_e$] at (h) {};
\node[dot,label=below:$ v $] at (v) {};
\node[dot,label=below:$ w $] at (w) {};
\node[dot,label=above:$ \widehat\theta(v) $] at (vp) {};
\node[dot,label=above:$ \widehat\theta(w) $] at (wp) {};
\path (v)--(w) node[tag,midway] {$ e\;(K) $};
\path (vp)--(wp) node[tag,midway] {$K$};
\draw[shared,->] (p0)--(p1);
\draw[shared,->] (p1)--(p2);
\draw[shared,->] (p2)--(p3);
\draw[shared,->] (p3)--(p4);
\draw[shared,->] (p4)--(p5);
\node[dot] at (p0) {};
\node[dot] at (p1) {};
\node[dot] at (p2) {};
\node[dot] at (p3) {};
\node[dot] at (p4) {};
\node[dot] at (p5) {};
\node[left] at (p0) {$a_e$};\node[below right] at (p5) {$b_e$};
\node[tag,below] at (0,-.05) {$P_e$};
\end{scope}
\node at (0.4,2.0) {Rim arc $e$ of type $K$};
\begin{scope}[shift={(7.4,-0.0)},font=\scriptsize]
\coordinate (p0) at (-1.6500,0);
\coordinate (p1) at (-1.1000,0);
\coordinate (p2) at (-0.5500,0);
\coordinate (p3) at (-0.0000,0);
\coordinate (p4) at (0.5500,0);
\coordinate (p5) at (1.1000,0);
\coordinate (p6) at (1.6500,0);
\coordinate (v) at (0,-1.15); \coordinate (vp) at (0,1.15);
\coordinate (h) at (2.85,-1.15); \coordinate (hp) at (2.85,1.15);
\draw[spoke] (p0)--(h);
\draw[spoke] (p0)--(hp);
\draw[spoke] (p1)--(h);
\draw[spoke] (p1)--(hp);
\draw[spoke] (p2)--(h);
\draw[spoke] (p2)--(hp);
\draw[spoke] (p3)--(h);
\draw[spoke] (p3)--(hp);
\draw[spoke] (p4)--(h);
\draw[spoke] (p4)--(hp);
\draw[spoke] (p5)--(h);
\draw[spoke] (p5)--(hp);
\draw[spoke] (p6)--(h);
\draw[spoke] (p6)--(hp);
\draw[black,thick] (v)--(h);\draw[black,thick,dashed] (vp)--(hp);
\draw[first,->] (v)--(p0);
\draw[first,->] (p6)--(v);
\draw[second,->] (vp)--(p0);
\draw[second,->] (p6)--(vp);
\node[dot,label=below:$ v $] at (v) {};
\node[dot,label=above:$ \widehat\theta(v) $] at (vp) {};
\node[dot,label=right:$ u $] at (h) {};
\node[dot,label=right:$ \widehat\theta(u) $] at (hp) {};
\path (v)--(h) node[tag,midway] {$e\;(K)$};
\path (vp)--(hp) node[tag,midway] {$ K $};
\path (p6)--(v) node[tag,pos=.52] {$K$};
\path (p6)--(vp) node[tag,pos=.52] {$K$};
\draw[shared,->] (p0)--(p1);
\draw[shared,->] (p1)--(p2);
\draw[shared,->] (p2)--(p3);
\draw[shared,->] (p3)--(p4);
\draw[shared,->] (p4)--(p5);
\draw[shared,->] (p5)--(p6);
\node[dot] at (p0) {};
\node[dot] at (p1) {};
\node[dot] at (p2) {};
\node[dot] at (p3) {};
\node[dot] at (p4) {};
\node[dot] at (p5) {};
\node[dot] at (p6) {};
\node[left] at (p0) {$a_e$};\node[below right] at (p6) {$b_e$};
\node[tag,below] at (0,-.05) {$P_e$};
\end{scope}
\node at (7.800000000000001,2.0) {Spoke $e$ of type $K$};
\begin{scope}[shift={(0.0,-4.7)},font=\scriptsize]
\coordinate (p0) at (-1.6500,0);
\coordinate (p1) at (-0.9900,0);
\coordinate (p2) at (-0.3300,0);
\coordinate (p3) at (0.3300,0);
\coordinate (p4) at (0.9900,0);
\coordinate (p5) at (1.6500,0);
\coordinate (v) at (1,-1.15); \coordinate (w) at (-1,-1.15);
\coordinate (vp) at (1,1.15); \coordinate (wp) at (-1,1.15);
\coordinate (h) at (2.85,0);
\draw[spoke] (p0) to[out=45,in=155] (h);
\draw[spoke] (p1) to[out=49,in=157] (h);
\draw[spoke] (p2) to[out=53,in=159] (h);
\draw[spoke] (p3) to[out=57,in=161] (h);
\draw[spoke] (p4) to[out=61,in=163] (h);
\draw[spoke] (p5) to[out=65,in=165] (h);
\draw[spoke] (v)--(h);
\draw[spoke] (w)--(h);
\draw[spoke] (vp)--(h);
\draw[spoke] (wp)--(h);
\draw[black,thick] (p2) to[out=53,in=159] (h);
\path (p2) to[out=53,in=159] node[tag,pos=.38] {$K$} (h);
\draw[first,->] (v)--(w);
\draw[first,->] (w)--(p0);
\draw[first,->] (p5)--(v);
\draw[second,->] (vp)--(wp);
\draw[second,->] (wp)--(p0);
\draw[second,->] (p5)--(vp);
\node[dot,label=right:$h_e$] at (h) {};
\node[dot,label=below:$ v $] at (v) {};
\node[dot,label=below:$ w $] at (w) {};
\node[dot,label=above:$ \widehat\theta(v) $] at (vp) {};
\node[dot,label=above:$ \widehat\theta(w) $] at (wp) {};
\path (v)--(w) node[tag,midway] {$ e\;(0) $};
\path (vp)--(wp) node[tag,midway] {$0$};
\draw[shared,->] (p0)--(p1);
\draw[shared,->] (p1)--(p2);
\path (p1)--(p2) node[tag,above,midway] {$K$};
\draw[shared,->] (p2)--(p3);
\draw[shared,->] (p3)--(p4);
\draw[shared,->] (p4)--(p5);
\node[dot] at (p0) {};
\node[dot] at (p1) {};
\node[dot] at (p2) {};
\node[dot] at (p3) {};
\node[dot] at (p4) {};
\node[dot] at (p5) {};
\node[left] at (p0) {$a_e$};\node[below right] at (p5) {$b_e$};
\node[tag,below] at (0,-.05) {$P_e$};
\end{scope}
\node at (0.4,-2.7) {Rim arc $e$ of type $0$};
\begin{scope}[shift={(7.4,-4.7)},font=\scriptsize]
\coordinate (p0) at (-1.6500,0);
\coordinate (p1) at (-1.1000,0);
\coordinate (p2) at (-0.5500,0);
\coordinate (p3) at (-0.0000,0);
\coordinate (p4) at (0.5500,0);
\coordinate (p5) at (1.1000,0);
\coordinate (p6) at (1.6500,0);
\coordinate (v) at (0,-1.15); \coordinate (vp) at (0,1.15);
\coordinate (h) at (2.85,-1.15); \coordinate (hp) at (2.85,1.15);
\draw[spoke] (p0)--(h);
\draw[spoke] (p0)--(hp);
\draw[spoke] (p1)--(h);
\draw[spoke] (p1)--(hp);
\draw[spoke] (p2)--(h);
\draw[spoke] (p2)--(hp);
\draw[spoke] (p3)--(h);
\draw[spoke] (p3)--(hp);
\draw[spoke] (p4)--(h);
\draw[spoke] (p4)--(hp);
\draw[spoke] (p5)--(h);
\draw[spoke] (p5)--(hp);
\draw[spoke] (p6)--(h);
\draw[spoke] (p6)--(hp);
\draw[black,thick] (v)--(h);\draw[black,thick,dashed] (vp)--(hp);
\draw[first,->] (v)--(p0);
\draw[first,->] (p6)--(v);
\draw[second,->] (vp)--(p0);
\draw[second,->] (p6)--(vp);
\node[dot,label=below:$ v $] at (v) {};
\node[dot,label=above:$ \widehat\theta(v) $] at (vp) {};
\node[dot,label=right:$ u $] at (h) {};
\node[dot,label=right:$ \widehat\theta(u) $] at (hp) {};
\path (v)--(h) node[tag,midway] {$e\;(0)$};
\path (vp)--(hp) node[tag,midway] {$ 0 $};
\draw[black,thick] (p2)--(h) node[tag,pos=.45] {$K$};
\draw[black,thick] (p2)--(hp) node[tag,pos=.45] {$K$};
\draw[shared,->] (p0)--(p1);
\draw[shared,->] (p1)--(p2);
\path (p1)--(p2) node[tag,above,midway] {$K$};
\draw[shared,->] (p2)--(p3);
\draw[shared,->] (p3)--(p4);
\draw[shared,->] (p4)--(p5);
\draw[shared,->] (p5)--(p6);
\node[dot] at (p0) {};
\node[dot] at (p1) {};
\node[dot] at (p2) {};
\node[dot] at (p3) {};
\node[dot] at (p4) {};
\node[dot] at (p5) {};
\node[dot] at (p6) {};
\node[left] at (p0) {$a_e$};\node[below right] at (p6) {$b_e$};
\node[tag,below] at (0,-.05) {$P_e$};
\end{scope}
\node at (7.800000000000001,-2.7) {Spoke $e$ of type $0$};

\end{tikzpicture}
\caption{Wheel pairs for the marked transformer, with $c=8$.
The solid blue and dashed red auxiliary rims share the path $P_e$,
of length $c-3$ for a rim arc and $c-2$ for a spoke.
Arcs and spokes labeled $K$ are marked, and all others have type $0$.}
\label{fig:marked:transformer-wheel-pairs}
\end{figure}

An attachment vertex receiving an arc from each of $v$ and
$\widehat\theta(v)$ lies in
$N_{R^0}^+(v)\cap N_{R^0}^+(\widehat\theta(v))$.
An attachment vertex with arcs to $v$ and $\widehat\theta(v)$ lies in
$N_{R^j}^-(v)\cap N_{R^j}^-(\widehat\theta(v))$,
where $j=K$ precisely when $e\in E(H_\Lambda^K)$ and $j=0$ otherwise.
For $e=vu\in E(H_\Lambda)$, both attachment vertices of $P_e$
also lie in $N_{H^0}(u)\cap N_{H^0}(\widehat\theta(u))$.
For such a spoke $e$, every internal vertex of $P_e$ has unmarked spokes to
both hubs, except the head of its marked arc, if present, which lies in
$N_{H^K}(u)\cap N_{H^K}(\widehat\theta(u))$.
Each choice of a rim vertex with two prescribed arcs uses an intersection in
\eqref{eq:marked:absorber-row-patterns}, every other choice has at most one
prescribed arc, and every choice has at most two prescribed spokes. Pairwise
separation of the rim vertices within $\Lambda$ or within $\Lambda'$ is not required.

To embed each path $P_e$, write it as $z_0\cdots z_\ell$, with
the two attachment vertices fixed. Here $\ell=c-3\ge5$ for
$e\in E(R_\Lambda)$ and $\ell=c-2\ge6$ for $e\in E(H_\Lambda)$.
When the path requires a type-$K$ arc, we choose
$z_1\to z_2\in E(R^K)$ and all its other arcs in $R^0$.
We choose $z_1,\ldots,z_{\ell-2}$ successively, using one prescribed
arc and the specified spoke types, and choose $z_{\ell-1}$ in
$N_{R^0}^+(z_{\ell-2})\cap N_{R^0}^-(z_\ell)$ with unmarked spokes
to the prescribed hubs, if any.
Since $\ell\ge5$, the last internal vertex $z_{\ell-1}$ differs
from $z_2$, the head of the type-$K$ arc when one is prescribed, so the
prescribed spokes at $z_{\ell-1}$ are unmarked.

\paragraph{Step 3: Attachment pairings and common-neighborhood factors.}
For $v\in V_\Lambda$, the paths $P_e=(a_e,\ldots,b_e)$ give
the attachment sets
\begin{equation*}
\begin{aligned}
 A_v^+&:=\{a_e:e=w\to v\in E(R_\Lambda)\},&
 A_v^-&:=\{b_e:e=v\to w\in E(R_\Lambda)\},\\
 B_v^+&:=\{a_e:e=vu\in E(H_\Lambda)\},&
 B_v^-&:=\{b_e:e=vu\in E(H_\Lambda)\}.
\end{aligned}
\end{equation*}
Each set has size $s_v$. For the pairings, fix $v\in V_\Lambda$ with $s_v>0$.
The vertices in $A_v^+\cup B_v^+$ receive
arcs from both $v$ and $\widehat\theta(v)$,
and those in $A_v^-\cup B_v^-$ have arcs into both $v$ and $\widehat\theta(v)$.
Exactly $k_v$ of the arcs from $B_v^-$ into each of $v,\widehat\theta(v)$ are marked.
To cancel the differences between $W_e$ and $W'_e$ at $v$ and
$\widehat\theta(v)$, we form $2s_v$ pairs, each of a vertex of $A_v^+$ and one
of $B_v^-$, or of a vertex of $A_v^-$ and one of $B_v^+$. Each pair gives two
wheels, one through $v$ and one through $\widehat\theta(v)$, sharing a hub.
Each pair contains exactly one vertex of $A_v^+\cup A_v^-$, so a bijection from the
$2s_v$ incident auxiliary arcs to $A_v^+\cup A_v^-$ assigns the pairs to these arcs. The pairs assigned at the two endpoints of $e$ use the hub $h_e$ of $W_e,W'_e$,
chosen after the assignments, and the pair assigned to $e$ at $v$ must avoid
the attachment vertex of $P_e$ at $v$, whose spoke to $h_e$ is already
prescribed in $W_e$.

For each of the $k_v$ marked arcs $e$ entering $v$, the spoke $vh_e$ must have
type $K$, so $e$ must receive a vertex of $A_v^+$.
Enumerate the arcs of $\Lambda$ entering $v$ as $e_1^-,\ldots,e_{s_v}^-$ and
those leaving $v$ as $e_1^+,\ldots,e_{s_v}^+$, and read indices modulo $s_v$.
The path of an arc $e_p^-$ entering $v$ has its attachment vertex at $v$ in
$A_v^+$, and that of an arc $e_p^+$ leaving $v$ has it in $A_v^-$.
If $s_v\ge2$, we give $e_p^-$ the vertex $a_{e_{p+1}^-}\in A_v^+$ and $e_p^+$
the vertex $b_{e_{p+1}^+}\in A_v^-$. If $s_v=1$, then $k_v=0$, as $k_v\le s_v$
and Step~1 removed the degree pair $(1,1)$, and we give $e_1^-$ the vertex
$b_{e_1^+}$ and $e_1^+$ the vertex $a_{e_1^-}$. As the paths $P_e$ are
disjoint, in both cases this is a bijection from the $2s_v$ arcs at $v$ onto
$A_v^+\cup A_v^-$ that gives no arc the attachment vertex of its own path at
$v$ and every marked arc entering $v$ a vertex of $A_v^+$.
We pair the $k_v$ vertices of $A_v^+$ given to marked arcs entering $v$ bijectively with the
vertices $b_g\in B_v^-$ indexed by the type-$K$ spokes $g=vu$ of $\Lambda$, the
other $s_v-k_v$ vertices of $A_v^+$ with the $b_g$ for the type-$0$ spokes $g$,
and $A_v^-$ with $B_v^+$.

We then choose distinct hubs $h_e\in U$.
The spokes of $h_e$ to the rims of $W_e,W'_e$ have the types
specified above. Its spokes to the four attachment vertices
assigned at the two endpoints of $e$ have type $0$.
For each auxiliary rim arc $e$, none of the four attachment vertices assigned
at its endpoints lies on $P_e$. Thus their spokes to $h_e$ are distinct
from those prescribed for $W_e,W'_e$.
For $e=v\to w$, the prescribed rim neighbors of $h_e$ in $\Lambda\cup\Lambda'$
are $v,w,\widehat\theta(v),\widehat\theta(w)$. The first two are
$(3d,\pi)$-separated as endpoints of an arc of $\Lambda\subseteq\mathcal Q$, the
last two as endpoints of its image in $\Lambda'\subseteq\mathcal Q$, and the
crossing pairs by the separation of the rim vertices of $\Lambda$ from those of $\Lambda'$ (Step~1). The other prescribed neighbors of $h_e$ are new vertices, so all
of them are $(3d,\pi)$-separated, as \eqref{eq:marked:absorber-hub-input}
requires. A hub of a wheel added in Step~1 has only one prescribed rim neighbor
in $L_1\cup L_2$, so its prescribed rim neighbors are also separated.
Each $h_e$ has prescribed spokes to $c+2$ vertices of the rims
of $W_e,W'_e$ and to four further attachment vertices.
If $e$ has type $0$, exactly one of these spokes
has type $K$ and $c+5$ have type $0$.
If $e$ has type $K$, exactly two have type $K$ and $c+4$ have type $0$.
These are precisely the two maximal cardinalities allowed in
\eqref{eq:marked:absorber-hub-input}, which supplies distinct unused hubs.

For each assigned pair of attachment vertices at $v$, we choose a
directed path of length $c-2$, with new internal vertices, from the vertex of
the pair that receives an arc from $v$ to the vertex that sends an arc to
$v$.
Let $h$ be its assigned hub. Write this path as $z_0\cdots z_{c-2}$. If
$z_{c-2}\to v$ has type $K$, every path arc and every spoke from an internal
path vertex to $h$ has type $0$. Otherwise we choose $z_1\to z_2$ and $z_2h$
of type $K$, with every other path arc and every other spoke from an internal
path vertex to $h$ of type $0$.
This gives two wheels, closed at $v$ and at $\widehat\theta(v)$,
with identical types on their shared edges.
We use the embedding order for the paths $P_e$, with $\ell=c-2$.
Each new internal vertex has one prescribed spoke at $h$.
The final two-edge connection is unmarked.
Let $\mathcal W_E:=\{W_e:e\in E(\Lambda)\}$ and
$\mathcal W'_E:=\{W'_e:e\in E(\Lambda)\}$. Let $\mathcal W_V$ and
$\mathcal W'_V$ be the indexed families of the wheels just
constructed for the assigned pairs, closed at $v$ and
$\widehat\theta(v)$, respectively, with one wheel for each assigned
pair at each $v\in V_\Lambda$.

For each $u\in U_\Lambda$, let
$Z_u:=\bigcup_{e\in E(H_\Lambda):\,u\in e}V(P_e)$.
Its size is $|Z_u|=(c-1)d_{H_\Lambda}(u)$.
The number of $z\in Z_u$ for which $zu,z\widehat\theta(u)$ have type $K$
is the number of type-$0$ spokes of $\Lambda$ at $u$, namely
$(c-1)d_{H_\Lambda^K}(u)=|Z_u|/c$.
Every other vertex of $Z_u$ has type-$0$ spokes to both $u$
and $\widehat\theta(u)$.
The sets $Z_u$ are disjoint.

Fix $u\in U_\Lambda$ and let $u':=\widehat\theta(u)$. The two factors chosen
below move the spokes from $Z_u$ to $u$ over to $u'$ in Step~4.
The set $Z_u$ avoids $I_V\cup X_{\rm ex}$.

We apply Claim~\ref{clm:marked:balanced-common-neighbourhoods} with
$\eta_{\rm cl}$, $(c-1)r_1$, $q_{u,u'}$, $\phi_{u,u'}$, $\kappa^{u,u'}$, $I_V$
and $Z_u$ playing the roles of $\eta$, $\sigma$, $q$, $\phi$, $\kappa$, $I$
and $Z$. The claim gives $A,B_1$. Let
$\psi:=\phi_{u,u'}|_{\mathcal C^{A,B_1}(u,u')}$ and $k:=|A|$.
By \eqref{eq:common:weight-count-input}, the claim and
\eqref{eq:paired-absorbers:template-bound} for $\mathcal T^{\rm all}_{(1,c-1)}$,
the weighting $\psi$ has cycle weight and absorber estimates at scale $n$,
with classes $A,B_1$, error $\eta_{\rm cl}$, coefficient bound $B_{\omega}$ and
absorber coefficient $a$, for $\mathcal T^{\rm all}_{(1,c-1)}$. As $a\le1$ and
$an\le k\le n$, the paragraph after
Definition~\ref{def:cycle:weight-absorber-estimates}, with $a$ playing the role of
$\lambda_0$, gives these estimates at scale $k$ with coefficient bound
$B_{\omega}a^{1-c}$.

Let $E_{\rm rim}^{\rm forb}$ consist of the physical rim edges of
$L_1\cup L_2$, those in $F_{\rm ex}$ and those used earlier in the
construction. Let $X_{\rm rim}$ be the set of auxiliary endpoints of the rim
arcs of $\mathcal Q$ whose physical images lie in $E_{\rm rim}^{\rm forb}$, so
it contains both $x$ and $y$ for such a type-$K$ arc $x\to y$, whose physical
image is $\{x,\pi(y)\}$. Physical injectivity assigns at most one auxiliary arc
to each edge of $E_{\rm rim}^{\rm forb}$, so
$|X_{\rm rim}|\le2|E_{\rm rim}^{\rm forb}|$. Let $X_{\rm old}$ be the set of
rim vertices used earlier, set
$X_{\rm spoke}:=\{z\in A\cup B_1:zu\in F_{\rm ex}\text{ or }zu'\in F_{\rm ex}\}$,
and
\begin{equation*}
 T_{\rm forb}:=(A\cup B_1)\cap
 \bigl((X_{\rm ex}\cap V)\cup X_{\rm spoke}\cup X_{\rm rim}
       \cup N_{\pi,3d}[(V(L_1\cup L_2)\cap V)\cup Z_u\cup X_{\rm old}]\bigr).
\end{equation*}
As $|X_{\rm ex}|+|F_{\rm ex}|\le b_{\rm ex}$, $|X_{\rm spoke}|\le|F_{\rm ex}|$,
$|E_{\rm rim}^{\rm forb}|\le|F_{\rm ex}|+2M^2$ and at most $M$ vertices have
been used, we have $|T_{\rm forb}|\le F_{\rm cl}$.

We apply Theorem~\ref{thm:simp:profile-finite-cleanup} with the parameters
of $t_{\rm cl}$ and with the following objects and parameters.
\begin{center}
\begin{tabular}{r|cccccc}
object/parameter & $F_{\rm cl}$ & $6d$ & $k$ & $A$ & $B_1$ & $\mathcal C^{A,B_1}(u,u')$\\\hline
playing the role of & $F_0$ & $\Delta_{\rm forb}$ & $k$ & $V_1$ & $V_2$ & $\mathcal C$
\end{tabular}

\smallskip
\begin{tabular}{r|ccccc}
object/parameter & $\psi$ & $T_{\rm forb}$ & $F_{\pi,\le3d}[A\cup B_1]$ & $|Z_u|/c$ & $Z_u$\\\hline
playing the role of & $\phi$ & $T_{\rm forb}$ & $J_0$ & $z$ & $Z$
\end{tabular}
\end{center}
This is possible, as $|Z_u\cap A|=|Z_u|/c\le r_1$, $|Z_u\cap B_1|=(c-1)|Z_u\cap A|$,
the maximum degree of $F_{\pi,\le3d}[A\cup B_1]$ is at most $6d$ and
$k\ge an\ge k_0$. It gives an independent set $S_u$ of
$F_{\pi,\le3d}[A\cup B_1]$ of size $ct_{\rm cl}$, disjoint from
$Z_u\cup T_{\rm forb}$, and edge-disjoint directed $C_c$-factors $D_u^2$ on
$S_u$ and $D_u^1$ on $S_u\cup Z_u$ from $\mathcal C^{A,B_1}(u,u')$, the factors called $D^0$ and $D^1$ in the theorem, each cycle of $D_u^1$
meeting $Z_u$ at most once. So every arc of either factor has an endpoint in
$S_u$. As $S_u\subseteq A\cup B_1$ avoids $T_{\rm forb}$, it contains no
vertex of $X_{\rm rim}\cup X_{\rm spoke}$. Hence no arc of either factor has
both endpoints in $X_{\rm rim}$, so none has its physical image in
$E_{\rm rim}^{\rm forb}$, and the spokes from $u$ and $u'$ to $S_u$, which are
new, avoid the forbidden physical edges. The spokes from $Z_u$ to $u,u'$ were
prescribed by the paths $P_e$ and avoid $F_{\rm ex}$.
The cycles of both factors have one vertex in $A$ and $c-1$ in $B_1$,
with the marked arc entering the vertex in $A$. The common spoke types
are $K$ on $A$ and $0$ on $B_1$.
Since $D_u^2$ and $D_u^1$ share no auxiliary rim arc and $\mathcal Q$ is
physically injective, the sets of physical rim edges used by the two factors
are disjoint. The vertices of $S_u$ are $(3d,\pi)$-separated from the
rim vertices of $L_1\cup L_2$ and from all earlier choices.

For $i=1,2$, define the marked wheel families
\begin{equation*}
 B_u^i:=\{W(C,u):C\in D_u^i\},\qquad
 B_u^{\prime i}:=\{W(C,u'):C\in D_u^i\}.
\end{equation*}
Every cycle in either factor has the required spokes at both hubs.
Perform these choices successively for all $u\in U_\Lambda$, adding
the vertices and physical edges just used to the bounded exclusions.

\paragraph{Step 4: Verifying the two wheel decompositions.}
We work in the vector space whose coordinates are the typed rim arcs
and spokes of $\mathcal Q$. Write $\chi_X$ for the
edge-indicator vector of a typed extended graph $X$ and $\ind_e$ for
the unit vector at an edge $e$. For an indexed wheel
family $\mathcal F$, let $\chi_{\mathcal F}:=\sum_{W\in\mathcal F}\chi_W$.
At each $v\in V_\Lambda$, the pairs of Step~3 use every vertex of
$A_v^+\cup A_v^-\cup B_v^+\cup B_v^-$ exactly once, with its prescribed arc
direction and type. At each endpoint of every auxiliary arc $e$ of $\Lambda$,
exactly one of the pairs assigned there has the hub $h_e$.
Consequently
\begin{equation*}
 \chi_{\mathcal W_E}-\chi_{\mathcal W'_E}-(\chi_{\mathcal W_V}-\chi_{\mathcal W'_V})
 =\chi_\Lambda-\chi_{\Lambda'}+
   \sum_u\sum_{z\in Z_u}
       \left(\ind_{zu}-\ind_{z\widehat\theta(u)}\right).
\end{equation*}
Each spoke in the last sum has its already specified common type
at $u$ and $\widehat\theta(u)$, and in the four families $B_u^1,B_u^{\prime1},B_u^2,B_u^{\prime2}$ the spokes from $S_u$ have the
common types $K$ on $A$ and $0$ on $B_1$. The vector
$\chi_{B_u^1}+\chi_{B_u^{\prime2}}-\chi_{B_u^{\prime1}}-\chi_{B_u^2}$ equals
$\sum_{z\in Z_u}(\ind_{zu}-\ind_{z\widehat\theta(u)})$.
Thus the indexed wheel families
\begin{equation*}
 \mathcal M:=\mathcal W_E\cup\mathcal W'_V\cup\bigcup_u(B_u^{\prime1}\cup B_u^2),
 \qquad
 \mathcal M':=\mathcal W'_E\cup\mathcal W_V\cup\bigcup_u(B_u^1\cup B_u^{\prime2})
\end{equation*}
satisfy $\chi_{\mathcal M}-\chi_{\mathcal M'}=\chi_\Lambda-\chi_{\Lambda'}$.

We first check that no auxiliary arc or spoke is repeated within
$\mathcal M$, that is, every coordinate of $\chi_{\mathcal M}$ is at most one.
The paths $P_e$ have pairwise disjoint vertex sets, and the
internal vertices of every subsequently constructed path are new.
The wheels in $\mathcal W'_V$ close at
$\widehat\theta(v)$, whereas the wheels in $\mathcal W_E$ meet $\Lambda\cup\Lambda'$
only in vertices of $\Lambda$.
At $h_e$ the spokes to the four vertices assigned to $e$ have their
rim endpoints outside $P_e$, so none repeats a spoke of $W_e$.
In a wheel of $\mathcal W'_V$ closed at $\widehat\theta(v)$, the two rim arcs at
$\widehat\theta(v)$ join $\widehat\theta(v)$ to the two attachment vertices of its
assigned pair. Each attachment vertex lies in exactly one
assigned pair, and no wheel of $\mathcal W_E$ meets $\widehat\theta(v)$. Every
other rim arc of this wheel, and every spoke of it other than the three spokes
from its hub to $\widehat\theta(v)$ and to the two attachment vertices, has a
rim endpoint among the internal vertices of the path constructed for the pair.
These vertices were chosen outside the earlier rim vertices.
On $Z_u$, the wheels in $B_u^{\prime1}$ use spokes at
$\widehat\theta(u)$, while the corresponding wheels in $\mathcal W_E$
use spokes at $u$.
Every other edge of a wheel in $B_u^{\prime1}$ or $B_u^2$ meets $S_u$.
The factors $D_u^1,D_u^2$ are edge-disjoint and have no edge
inside $Z_u$. The sets $S_u\cup Z_u$ are pairwise disjoint, also when the
images $\widehat\theta(u)$ coincide, as the sets $Z_u$ are disjoint and each
$S_u$ avoids the earlier rim vertices. Distinct edges of $\Lambda$ have
distinct images in $\Lambda'$ because $\widehat\theta$ is edge-bijective, and
every rim arc of $\Lambda'$ has distinct endpoints. So the two wheels of
$\mathcal W'_V$ with hub $h_e$ have distinct spokes at $h_e$, even when
$\widehat\theta$ is not injective.

Each edge of $\Lambda$ lies in its wheel $W_e$, and every other edge of a wheel
in $\mathcal M$ has an endpoint outside $V(\Lambda\cup\Lambda')$. So
$\mathcal M$ covers every edge of $\Lambda$ once and no edge of $\Lambda'$, and
the identity gives
$\chi_{\mathcal M'}=\chi_{\mathcal M}-\chi_\Lambda+\chi_{\Lambda'}$. As
$\Lambda,\Lambda'$ are vertex-disjoint, this is zero on $E(\Lambda)$, one on
$E(\Lambda')$ and equal to $\chi_{\mathcal M}\le1$ elsewhere. So no auxiliary
arc or spoke is repeated within $\mathcal M'$, which covers every edge of
$\Lambda'$ once and no edge of $\Lambda$. Both $(\bigcup\mathcal M)-\Lambda$
and $(\bigcup\mathcal M')-\Lambda'$ have indicator vector
$\chi_{\mathcal M}-\chi_\Lambda=\chi_{\mathcal M'}-\chi_{\Lambda'}$, so they
are the same graph $T^+$.
Physical injectivity of $\mathcal Q$ gives distinct physical images
to distinct rim arcs, including arcs of different types. Spokes retain
their endpoints and belong to a simple bipartite graph on $V,U$.
Their physical images are distinct from all rim edges.
Thus each of $\mathcal M,\mathcal M'$ is a packing, the auxiliary
edge partitions give physical edge partitions, and $T^+$
is physical-edge-disjoint from both $\Lambda$ and $\Lambda'$.
Set $T:=T^+\cup P_1\cup P_2$. Then
\begin{equation*}
 L_1\cup T=(\Lambda\cup T^+)\cup P_2,\qquad
 L_2\cup T=(\Lambda'\cup T^+)\cup P_1.
\end{equation*}
These are edge-disjoint unions of graphs with marked $c$-wheel decompositions.
All new edges have a new endpoint, and all physical edges of $T$
avoid $F_{\rm ex}$ and the physical edges of $L_1\cup L_2$. The count
of new vertices above gives $|N_T|\le K_{\rm tr}$ for every allowed
choice of $X_{\rm ex},F_{\rm ex}$. This proves the claim.
\end{proof}

\paragraph{Embedding the five graphs and assembling the absorber.}
For the given $L$, we first embed the five graphs of
\eqref{eq:marked:four-maps}, then obtain the four transformers from
Claim~\ref{clm:marked:close-root-transformer} one after another, and assemble
$A_L$. We use the bounds for choosing rim vertices and hubs. New vertices avoid $I_V\cup I_U\cup I_0$ and
previously used vertices. New physical edges avoid
$E_{\rm phys}(L)\cup F_0$ and previously used physical edges.
We choose all new rim vertices separated from $V(L)\cap V$ and
from earlier choices.
For $j\in\{0,K\}$, to embed the expansion of a type-$j$ arc
$x\to y$, which need not belong to $R^j$, we choose
$y'\in N_{R^j}^+(x)$ and then
$x'\in N_{R^j}^-(y)$, subject to the exclusions above. The distinguished arc
$x'\to y'$ is deleted in the expansion, so it need not belong to $\mathcal Q$.
We complete the path of the new wheel from $y'$ to $x'$ as in Step~2. For
$j=0$ only its second arc is marked, and for $j=K$ none is. We choose the hub
last, with one marked and $c-1$ unmarked prescribed spokes on separated
vertices, the marked one at the head of the marked arc of the path for $j=0$
and at $y'$ for $j=K$. For an arc attachment, we start with $x$ in place of
$x'$, choose $y'\in N_{R^j}^+(x)$ and complete the wheel in the same way.

To expand a spoke $xu$ of type $j$, we first choose a new hub $u'$ with
$xu'\in E(H^j)$ and then a new rim vertex $x'$ with $x'u\in E(H^j)$.
Equation~\eqref{eq:marked:absorber-hub-input}, applied to the single
prescribed vertex $x$, supplies $u'$. Equation~\eqref{eq:marked:absorber-vertex-input},
with $B_R=V$ and prescribed hub set $\{u\}$, then supplies $x'$. The spoke
$x'u'$ of the new wheel is deleted in the expansion, so it need not belong to
$\mathcal Q$.
Choose the in-neighbor $w$ and the out-neighbor of $x'$ on the rim of the new wheel, both in $N_{H^0}(u')$, so that the arc entering $x'$ has type $j$ and the arc leaving $x'$ has type $0$. Join this out-neighbor to $w$ by a directed path of length $c-2$, with a spoke to $u'$ at each of its vertices. If $j=K$, all arcs of this path and all these spokes have type $0$. If $j=0$, the second arc of the path has type $K$ by the choice of the expansion wheel, the spoke at its head has type $K$, and all other arcs of the path and spokes to $u'$ have type $0$. In both cases the final two arcs have type $0$, so their common vertex can be chosen in
$N_{R^0}^+(z)\cap N_{R^0}^-(w)\cap N_{H^0}(u')$, where $z$ precedes it on the path.
For a spoke attachment, we start with $x$ in place of $x'$ and $u'$ chosen as
above, keep the spoke $xu'$ and complete the wheel in the same way. When
Claim~\ref{clm:marked:close-root-transformer} is applied, the additional wheels
of Step~1 of its proof at a vertex $v$ and at $\theta(v)$ are embedded by this
construction with $j=K$. For each
wheel of $J$, we first choose its marked head by
\eqref{eq:marked:absorber-vertex-input} with $B_R=V$ and no prescribed hub,
embed the wheel through it in the same way, and then embed the wheels attached
to it.

Using these expansions, we embed $L'_{\rm exp},J'_{\rm exp}$
and $\Gamma$ on new vertices. The original edges of $L',J'$ and
$\Gamma_0$ are deleted during expansion, so none is required to
belong to $\mathcal Q$. The five embedded graphs are vertex-disjoint.
By the choice of new rim vertices, for each of the four homomorphisms, every rim vertex of the source
is at $\pi$-distance greater than $3d$ from every rim vertex of the target. The rim vertices of $L$ need not be pairwise
$(3d,\pi)$-separated. Let $\mathcal D$ be the union of the five graphs in
\eqref{eq:marked:four-maps}. For $i=1,\ldots,4$, let
$\mathcal D_{<i}:=\mathcal D\cup T_1\cup\cdots\cup T_{i-1}$ and apply
Claim~\ref{clm:marked:close-root-transformer} to the $i$th map to
obtain $T_i$, taking
\begin{equation*}
\begin{aligned}
 X_{\rm ex}&:=I_0\cup\bigl(V(\mathcal D_{<i})\cap U\bigr)
                 \cup N_{\pi,3d}[V(\mathcal D_{<i})\cap V],\\
 F_{\rm ex}&:=F_0\cup E_{\rm phys}(\mathcal D_{<i}).
\end{aligned}
\end{equation*}
The five graphs have at most $5r_0$ vertices, and each earlier
transformer adds at most $K_{\rm tr}$, so $|V(\mathcal D_{<i})|\le m_0+M$.
The hubs in $V(\mathcal D_{<i})$ and the rim vertices at $\pi$-distance at
most $3d$ from $V(\mathcal D_{<i})\cap V$ together number at most
$(6d+1)(m_0+M)$.
Each endpoint of an edge in $E_{\rm phys}(\mathcal D_{<i})$ belongs to
$V(\mathcal D_{<i})$ or is the successor of a rim vertex of $\mathcal D_{<i}$.
Thus $|E_{\rm phys}(\mathcal D_{<i})|\le4(m_0+M)^2$.
As $|I_0|+|F_0|\le f$, we have $|X_{\rm ex}|+|F_{\rm ex}|\le b_{\rm ex}$.
The claim gives $E_{\rm phys}(T_i)\cap E_{\rm phys}(\mathcal D_{<i})=\varnothing$.
Set
\begin{equation*}
A_L:=(L_{\rm att}-L)\cup T_1\cup L'_{\rm exp}
       \cup T_2\cup\Gamma\cup T_3\cup J'_{\rm exp}
       \cup T_4\cup J_{\rm att}.
\end{equation*}
The new rim vertices from the five graphs were chosen mutually
$(3d,\pi)$-separated and $(3d,\pi)$-separated from $V(L)\cap V$.
At each subsequent step, the new rim vertices of $T_i$ are mutually
$(3d,\pi)$-separated by the claim and avoid
$N_{\pi,3d}[V(\mathcal D_{<i})\cap V]$. It follows that the new rim vertices of $A_L$ are
mutually $(3d,\pi)$-separated and $(3d,\pi)$-separated from $V(L)\cap V$.
To decompose $A_L$ into marked $c$-wheels, partition its edges among the five subgraphs
\begin{equation*}
L_{\rm att}-L,\quad T_1\cup L'_{\rm exp},
 \quad T_2\cup\Gamma,\quad
 T_3\cup J'_{\rm exp},\quad T_4\cup J_{\rm att}.
\end{equation*}
For $A_L\cup L$, use the partition
\begin{equation*}
L_{\rm att}\cup T_1,\quad L'_{\rm exp}\cup T_2,
 \quad\Gamma\cup T_3,\quad
 J'_{\rm exp}\cup T_4,\quad J_{\rm att}.
\end{equation*}
Each group containing $T_i$ has a marked $c$-wheel decomposition by
Claim~\ref{clm:marked:close-root-transformer}.
The graphs $L_{\rm att}-L$ and $J_{\rm att}$ are unions of edge-disjoint
marked $c$-wheels by construction. As in Step~4, physical injectivity of
$\mathcal Q$ makes both partitions physical edge partitions. Among the five graphs,
only $L_{\rm att}$ meets $V(L)$, and its added edges have
new endpoints. Every transformer edge has an endpoint outside
$V(\mathcal D)$. Thus no edge of $A_L$ joins two vertices of $L$. All new
physical edges avoid $E_{\rm phys}(L)\cup F_0$, and all new vertices avoid
$I_V\cup I_U\cup I_0$. The five graphs have at most $5r_0$ vertices and the four
transformers at most $4K_{\rm tr}$ new vertices, so $|N_L|\le M$. Hence $A_L$
is the required absorber.
\end{proof}

\part{Exact completion by iterative absorption}
\label{part:completion}

This part proves Propositions~\ref{prop:completion:ordinary-construction}
and~\ref{prop:completion:marked-construction}. On a successful sampling
outcome, each gives a bounded extended subgraph $\mathcal A$ of the random completion
subgraph $\mathcal B$ with the following property. Every divisible completion
host $\mathcal R$, physically injective in the marked case, has a wheel
decomposition if it contains $\mathcal A$, agrees with $\mathcal B$ on the
subgraph induced by the sets $I\subseteq V$ and $J\subseteq U$ that the
proposition fixes before sampling, and $\mathcal R-\mathcal A$ differs from
$\mathcal B$ in at most $\zeta_{\rm rem}n$ incidences at each vertex and hub,
auxiliary and physical in the marked case. In Part~\ref{part:main-proof}, the rim
of such a completion host represents the edges of the $2|U|$-regular graph $S$ of a class (Section~\ref{sec:overview:reserved}) left after embedding the
unreserved parts of the factors of that class,
and its spokes represent the rim vertices that the wheels at each hub must cover, with
type-$K$ spokes at the marked heads in the marked case. These completion hosts
are unknown when $\mathcal A$ is chosen, so one $\mathcal A$ must serve them
all.
Sections~\ref{sec:family:ordinary-preparation}
and~\ref{sec:family:long-preparation} use the decompositions to complete the
reserved cycles and paths, respectively.

In the proof of Keevash and Staden, after the approximate decomposition and a
greedy embedding, the auxiliary digraph of the leftover edges is a small
perturbation of a sampled one, and one of their decomposition
theorems~\cite[Theorems~3.1 and~3.3]{KeevashStaden2022} completes its decomposition. As in their proof, we decompose a small perturbation of a random subgraph,
but by iterative absorption~\cite{BKLO2016,BarberEtAl2020Minimalist} along a
vortex (Definition~\ref{gls:vortex}). Each cover-down step
(Lemmas~\ref{lem:completion:ordinary-cover-down}
and~\ref{lem:completion:marked-cover-down}) covers every rim edge and spoke of the current remainder with an endpoint outside the next pair of the vortex, keeps the subgraph
induced by the pair one level deeper than the next pair, if any, unchanged, and uses the hub factors,
endpoint assignments (or triangle factors for ordinary $3$-wheels) and selection of
Part~\ref{part:covering-absorbers}. The first remainder is $\mathcal R-\mathcal A$. The terminal remainder, a divisible extended subgraph of $\mathcal B$ inside the last vortex pair, is absorbed by
$\mathcal A$, the union of absorbers from
Theorems~\ref{thm:new:ordinary-relative-absorber}
and~\ref{thm:new:marked-relative-absorber} chosen in $\mathcal B$ one after
another before the iteration, one for each such subgraph.
Section~\ref{sec:completion:bounded} states the outcome of the iteration and the
properties of $\mathcal A$ as two lemmas for each kind of wheel, the cover-down lemma
(Lemmas~\ref{lem:completion:ordinary-vortex} and~\ref{lem:completion:marked-vortex})
and the lemma on the terminal absorbers
(Lemmas~\ref{lem:completion:ordinary-absorbers} and~\ref{lem:completion:marked-absorbers}),
and deduces the two propositions from them.
Sections~\ref{sec:completion:ordinary-cover-down}
and~\ref{sec:completion:marked-cover-down} each state the cover-down step for a completion host close
to the random completion subgraph and construct its packing from four lemmas on such completion hosts
(Lemmas~\ref{lem:completion:ordinary-near:balance}--\ref{lem:completion:ordinary-near:packing}
and~\ref{lem:completion:marked-near:balance}--\ref{lem:completion:marked-near:packing}).
Section~\ref{subsec:completion:reference-estimates} proves sampling estimates
for counts defined before sampling. Section~\ref{sec:completion:proof} deduces these eight
lemmas from them, from further concentration bounds and from the stability
bounds of Sections~\ref{subsec:completion:ordinary-comparisons}
and~\ref{subsec:completion:marked-comparisons}, and then proves the cover-down lemma
and the lemma on the terminal absorbers.
For ordinary wheels, the vortex of rim-vertex and hub sets, the absorbers set aside for
every terminal remainder and the iterated cover-down follow the proof of the main theorem
in Chapter~2 of the third author's thesis~\cite[Section~2.9]{Oviedo2024Thesis}, which
decomposes one fixed extended graph with a complete spoke graph. What is new here is that one bounded
$\mathcal A$, chosen before $\mathcal R$ is known, serves every divisible completion host $\mathcal R$ close to the
random completion subgraph as above, that the estimates at each level of the vortex where a cover-down step is applied are proved for this subgraph,
before $\mathcal R$ is known, and are carried to the remainder on that level, and that the
cover-down also handles marked wheels.

\section{Completion after sparse changes}
\label{sec:completion:bounded}
The two propositions are proved in Section~\ref{subsec:completion:along-vortex}. The
first cover-down step tolerates
$\Delta_*((\mathcal R-\mathcal A)\triangle\mathcal B)\le\zeta_{\rm rem}n$, but
later vortex pairs eventually become much smaller than $\zeta_{\rm rem}n$, so
we require $\mathcal R[I\cup J]=\mathcal B[I\cup J]$.

The random completion subgraphs are constructed from a graph $P$ on $V$, a disjoint hub
set $U$ and a permutation $\pi$ of $V$, with an integer separation parameter
$d\ge2$ (Definitions~\ref{def:ordinary-local-reference}
and~\ref{def:completion:marked-sample}). Their rims keep only edges or arcs
whose endpoints have $\pi$-distance greater than $3d$, and their spokes come
from the interval families $\mathcal X_u^g$ and the label-color variables
$B_{u,x}$. For $v\in V$ and $u\in U$, the parameters $a_u,b_u$ are the
probabilities that $vu$ is assigned to approximate packing as a type-$K$ or
type-$0$ spoke, respectively. Within each class, completion and approximate
packing use the same interval families and the same variables $B_{u,x}$. The
maximum degree $\Delta_*$ and the symmetric difference of extended graphs are those of
Section~\ref{subsec:pr:representations}.

\subsection{Ordinary completion after sparse changes}
Let $P$ be a graph on $V$, let $U$ be disjoint from $V$, let $\pi$
be a permutation of $V$, and let $d\ge2$ be an integer.
An ordinary completion host $\mathcal Q=(V,U,R,H)$
on $(P,V,U,\pi)$ with separation parameter $d$
(Definition~\ref{def:completion:ordinary-host}) has a graph $R$
on $V$ and a bipartite graph $H$ on $(V,U)$.
Every rim edge $xy$ satisfies $\operatorname{dist}_\pi(x,y)>3d$ and belongs to $E(P)$.
For an integer $r\ge3$, $\mathcal Q$ is $r$-wheel-divisible (Section~\ref{gls:ordinary-wheel-divisibility}) when $d_R(v)=2d_H(v)$ for every
$v\in V$ and $r\mid d_H(u)$ for every $u\in U$.

\begin{proposition}
\label{prop:completion:ordinary-construction}
Let $r\ge3$ be an integer, let $\alpha_0>0$,
and let $0<\varrho_*\le1$ and $0<s_*\le1/100$. Suppose that
\begin{equation}
 0<\zeta_{\rm rem}\ll\epsilon
 \ll\alpha_0,\varrho_*,s_*,1/r.
 \label{eq:completion:ordinary-input-hierarchy}
\end{equation}
For every pair of integers $d\ge2$,
$L_0\ge1$ and every $\chi\in(0,1)$, there are integers
$M_{\rm abs},n_{\rm comp}\ge1$ for which the following holds.

Let $P$ be a simple $D$-regular graph on $V$, where $|V|=n\ge n_{\rm comp}$
and $D\ge(\delta_{C_r}+\alpha_0)n$.
Let $U$ be disjoint from $V$, let
$\varrho:=2|U|/D\in[\varrho_*,1]$, and let $s\in[s_*,1/100]$.
Let $a_u,b_u\ge0$ such that $a_u\le1/8$ and $s+b_u\le1-(1+1/d)a_u$ for all $u\in U$.

Then there are $I\subseteq V$, $J\subseteq U$ and a permutation
$\pi$ of $V$, all fixed before sampling, such that
$|I|=\lfloor\epsilon n\rfloor$, $|J|=\lfloor\epsilon|U|\rfloor$ and $\pi(I)=I$. Every cycle of $\pi$ has
length greater than
$\max\{10d,L_0\}$.
Let $\mathcal B$ be the ordinary random completion subgraph on $(P,V,U,\pi)$
with parameters $\varrho,s,d,(a_u),(b_u)$.

With probability at least $1-\chi-n^{-12}$, there is an extended
subgraph $\mathcal A\subseteq\mathcal B$ with $|V(\mathcal A)|\le M_{\rm abs}$
and $\mathcal A[I\cup J]=\varnothing$ such that
every ordinary $r$-wheel-divisible completion host $\mathcal R$
on $(P,V,U,\pi)$ with separation parameter $d$ satisfying
\begin{equation}
 \mathcal A\subseteq\mathcal R,\qquad
 \mathcal R[I\cup J]=\mathcal B[I\cup J],\qquad
 \Delta_*\bigl((\mathcal R-\mathcal A)\triangle\mathcal B\bigr)
       \le\zeta_{\rm rem}n
 \label{item:completion:perturbation:ordinary}
\end{equation}
has an $r$-wheel decomposition.
\end{proposition}

\subsection{Marked completion after sparse changes}
Let $P$ be a graph on $V$, let $U$ be disjoint from $V$, let $\pi$
be a permutation of $V$, and let $d\ge2$ be an integer.
A marked completion host $\mathcal Q=(V,U,R^0,R^K,H^0,H^K)$
on $(P,V,U,\pi)$ with separation parameter $d$
(Definition~\ref{def:completion:marked-host}) has digraphs $R^0,R^K$
on $V$ and edge-disjoint bipartite graphs $H^0,H^K$ on $(V,U)$.
Every rim arc $x\to y$ satisfies $\operatorname{dist}_\pi(x,y)>3d$.
Its physical image is $\{x,y\}$ in type $0$ and $\{x,\pi(y)\}$ in
type $K$, and belongs to $E(P)$. As in Definition~\ref{gls:physical-injectivity}, $\mathcal Q$ is physically injective if
distinct arcs of $R^0\mathbin{\dot\cup} R^K$ have distinct physical images.
The spoke graphs satisfy
$N_{H^0}(u)\cap\pi(N_{H^K}(u))=\varnothing$ for every $u\in U$.
Write $R:=R^0\mathbin{\dot\cup} R^K$ and $H:=H^0\mathbin{\dot\cup} H^K$.
For an integer $c\ge3$, $\mathcal Q$ is marked $c$-wheel-divisible
(Definition~\ref{def:marked-wheel-divisibility}) when
\begin{equation*}
\begin{aligned}
 d_R^+(v)=d_R^-(v)&=d_H(v),\quad d_{R^K}^-(v)=d_{H^K}(v) &&(v\in V),\\
 d_{H^0}(u)&=(c-1)d_{H^K}(u) &&(u\in U).
\end{aligned}
\end{equation*}

\begin{proposition}
\label{prop:completion:marked-construction}
Let $\alpha_0>0$, $0<\varrho_*\le1$ and
$0<s_*\le1/100$.
There is an integer $c_0=c_0(\alpha_0,\varrho_*,s_*)\ge8$ such that,
for every integer $c\ge c_0$, the following holds.
Suppose that
\begin{equation}
 0<\zeta_{\rm rem}\ll\epsilon
 \ll\alpha_0,\varrho_*,s_*,1/c.
 \label{eq:completion:marked-input-hierarchy}
\end{equation}
For every pair of integers $d\ge2$,
$L_0\ge1$ and every $\chi\in(0,1)$, there are integers
$M_{\rm abs},n_{\rm comp}\ge1$ for which the following holds.

Let $P$ be a simple $D$-regular graph on $V$, where $|V|=n\ge n_{\rm comp}$
and $D\ge(1/2+\alpha_0)n$.
Let $U$ be disjoint from $V$, let
$\varrho:=2|U|/D\in[\varrho_*,1]$, and let $s\in[s_*,1/100]$.
Let $t:=s/(c-1)$ and let $a_u,b_u\ge0$ such that $t+a_u\le1/8$ and $s+b_u\le1-(1+1/d)(t+a_u)$ for all $u\in U$.

Then there are $I\subseteq V$, $J\subseteq U$ and a permutation
$\pi$ of $V$, all fixed before sampling, such that
$|I|=\lfloor\epsilon n\rfloor$, $|J|=\lfloor\epsilon|U|\rfloor$ and $\pi(I)=I$. Every cycle of $\pi$ has
length greater than
$\max\{10d,L_0\}$.
Let $\mathcal B$ be the marked random completion subgraph on $(P,V,U,\pi)$
with parameters $c,\varrho,s,d,(a_u),(b_u)$.

With probability at least $1-\chi-n^{-12}$, there is a typed extended
subgraph $\mathcal A\subseteq\mathcal B$ with $|V(\mathcal A)|\le M_{\rm abs}$
and $\mathcal A[I\cup J]=\varnothing$ such that
every physically injective, marked $c$-wheel-divisible
completion host $\mathcal R$ on $(P,V,U,\pi)$ with separation parameter $d$ satisfying
\begingroup\displaywidowpenalty=10000
\begin{equation}
 \mathcal A\subseteq\mathcal R,\qquad
 \mathcal R[I\cup J]=\mathcal B[I\cup J],\qquad
 \Delta_*\bigl((\mathcal R-\mathcal A)\triangle\mathcal B\bigr)
       \le\zeta_{\rm rem}n
 \label{item:completion:perturbation:marked}
\end{equation}\endgroup
has a marked $c$-wheel decomposition.
\end{proposition}

\subsection{Vortices on rim vertices and hubs}
Our vortex consists of nested sets of rim vertices and hubs (see
\cite[Definition~4.1 and Lemma~4.3]{GlockThreshold2019} and
\cite[Definition~3.6, Lemma~3.7 and the proof of Theorem~1.2]{BarberEtAl2020Minimalist}).
We\phantomsection\label{gls:vortex:levels} call the pair $(V_i,U_i)$ of Definition~\ref{gls:vortex} \emph{level}~$i$
of the vortex, and we fix both sequences before drawing the random completion subgraph
$\mathcal B$. The size of each hub
set determines the target degree in $P$ into the corresponding set of rim
vertices. After each cover-down step, every remaining spoke joins a rim vertex
in the next set to a hub in the next hub set. In the proofs of the
propositions, Lemma~\ref{lem:writing:nested-pairs} provides the vortex and
Lemma~\ref{lem:writing:shell-permutation} a permutation $\pi$ with long cycles
that preserves every $V_i$.

\begin{definition}[Vortex]\label{gls:vortex}
Let $\beta,\varrho_*>0$, $0<\epsilon<1/4$ and $m_*\in\mathbb N$.
Let $P$ be a $D$-regular graph on $V$, where $|V|=n\ge1$ and
$D>0$, and let $U$ be disjoint from $V$ with
$\varrho:=2|U|/D\in[\varrho_*,1]$.
A \emph{$(\beta,\epsilon,\varrho_*,m_*)$-vortex} for $(P,U)$ is a
pair of nested sequences
\begin{equation*}
 V=V_0\supseteq\cdots\supseteq V_\ell,\qquad
 U=U_0\supseteq\cdots\supseteq U_\ell
 \qquad(\ell\ge0).
\end{equation*}
With $n_i:=|V_i|$, $u_i:=|U_i|$ and $D_i:=2u_i/\varrho$,
these sequences satisfy the following conditions:
\begin{enumerate}[label=\textup{(V\arabic*)}]
\item
$n_{i+1}=\lfloor\epsilon n_i\rfloor$ for $0\le i<\ell$, and
$\epsilon m_*/2\le n_\ell<m_*$.
\item
$u_{i+1}=\lfloor\epsilon u_i\rfloor$ for $0\le i<\ell$.
\item
For $1\le i\le\ell$ and $v\in V_{\max\{0,i-2\}}$,
\begin{equation}
 D_i=\frac Dn n_i\pm \beta n_i,\qquad
 d_P(v;V_i)=\frac{2u_i}{\varrho}\pm \beta n_i.
 \label{eq:family:real-centres}
\end{equation}
\end{enumerate}
\end{definition}

\begin{lemma}
\label{lem:writing:nested-pairs}
Let $\beta,\varrho_*>0$ and $0<\epsilon<1/4$.
There is an integer $m_0$ such that the following holds for all
integers $n\ge m_*\ge m_0$.
Let $P$ be a $D$-regular graph on $V$, where $|V|=n$ and $D>0$,
and let $U$ be disjoint from $V$ with
$\varrho:=2|U|/D\in[\varrho_*,1]$.
Then $(P,U)$ admits a $(\beta,\epsilon,\varrho_*,m_*)$-vortex.
\end{lemma}
\begin{proof}
Let $m_0\ge\max\{4/\epsilon,8/(\beta\epsilon),12/(\beta\epsilon\varrho_*)\}$ be an integer
such that $\sum_{N\ge\epsilon m_0/2}8N\epsilon^{-2}\exp(-\beta^2N/8)<1$, where the sum is
over integers $N$.
Starting with $n_0:=n$ and $u_0:=|U|$, define
$n_{i+1}:=\lfloor\epsilon n_i\rfloor$ and
$u_{i+1}:=\lfloor\epsilon u_i\rfloor$, stopping at the first
$n_\ell<m_*$. As $n_0=n\ge m_*$, we have $\ell\ge1$ and $n_{\ell-1}\ge m_*$.
With $\epsilon m_*\ge\epsilon m_0\ge4$, this gives
$n_\ell\ge\epsilon m_*-1\ge\epsilon m_*/2$. So $n_0>n_1>\cdots>n_\ell\ge\epsilon m_*/2\ge\max\{2,4/\beta\}$.

Order the vertices of $V$ uniformly at random, and let $V_i$ consist of the first $n_i$
vertices, for $0\le i\le\ell$. Fix $i\in[\ell]$ and a position $q\le n_{\max\{0,i-2\}}$,
and condition on the vertex $v$ in position $q$. The other vertices in the first $n_i$
positions form a uniform subset of $V\setminus\{v\}$ of size
$n_i-\ind_{\{q\le n_i\}}$, which is at least $1$ and at most $\epsilon n<n-1$. So the conditional mean of $d_P(v;V_i)$ is
$\frac D{n-1}(n_i-\ind_{\{q\le n_i\}})$. This differs from $\frac Dnn_i$ by at most $1$, as
$D\le n-1$ and $n_i\le n$. By
Lemma~\ref{lem:simp:product-sampling}, for this one subset of size at most $n_i$ with exchange
bound $1$, and with $\beta n_i/4$ playing the role of $t$, the conditional probability that
$d_P(v;V_i)$ differs from its mean by at least $\beta n_i/4$ is at most
$2\exp(-\beta^2n_i/8)$. As $\beta n_i/4\ge1$, the vertex $v$ in position $q$ therefore
satisfies $d_P(v;V_i)=\frac Dnn_i\pm\frac\beta2n_i$
except with probability at most $2\exp(-\beta^2n_i/8)$. For each $i$ there are
$n_{\max\{0,i-2\}}\le4n_i/\epsilon^2$ positions $q$, since
$n_j<(n_{j+1}+1)/\epsilon\le2n_{j+1}/\epsilon$ for $j<\ell$. As the integers
$n_1,\ldots,n_\ell$ are distinct and at least $\epsilon m_0/2$, the choice of $m_0$ shows
that the union bound over all $i\in[\ell]$ and all these positions is less than one.
So there is an ordering for which this estimate holds for all $i\in[\ell]$ and
all $v\in V_{\max\{0,i-2\}}$.

We choose nested sets $U_i$ of sizes $u_i$. Set $a:=|U|/n$ and
$e_i:=u_i-a n_i$, so $e_0=0$, and $a=\varrho D/(2n)\in(0,1/2]$ as $\varrho\le1$
and $D<n$.
Writing
$r_i:=\epsilon n_i-n_{i+1}$ and $s_i:=\epsilon u_i-u_{i+1}$,
we have $r_i,s_i\in[0,1)$ and
$e_{i+1}=\epsilon e_i+a r_i-s_i$. Hence
$|e_i|<\frac1{1-\epsilon}$ and $\left|\frac{2u_i}{\varrho}-\frac Dn n_i\right| <\frac{2}{(1-\epsilon)\varrho_*}<\frac3{\varrho_*}$.
Since $n_i\ge n_\ell\ge\epsilon m_*/2$ and $m_*\ge12/(\beta\epsilon\varrho_*)$, the last
bound is at most $\beta n_i/2$. The two estimates give
\eqref{eq:family:real-centres}.
\end{proof}

\begin{lemma}
\label{lem:writing:shell-permutation}
Let $h\ge1$ and $t\ge0$ be integers, and let
$V=V_0\supseteq V_1\supseteq\cdots\supseteq V_t$ be finite sets.
Suppose every nonempty $V_i\setminus V_{i+1}$ and the terminal set
$V_t$ have at least $h$ elements. Then there is a permutation $\pi$ of
$V$, all of whose cycles have length at least $h$, such that
$\pi(V_i)=V_i$ for all $0\le i\le t$.
\end{lemma}
\begin{proof}
Put one cyclic permutation on each nonempty set
$V_i\setminus V_{i+1}$ and one on $V_t$. Their disjoint union has all
the asserted properties.
\end{proof}

\subsection{Cover-down and terminal absorbers}
\label{subsec:completion:along-vortex}
Each proposition follows from two lemmas, stated for a vortex and a
permutation $\pi$ fixed before sampling
(Settings~\ref{set:completion:ordinary-vortex} and~\ref{set:completion:marked-vortex}).
There $(I,J)$ is level $1$ of the vortex and $Z$ is the union of the two sets of its
last level. On a successful sampling outcome, the cover-down lemma
(Lemma~\ref{lem:completion:ordinary-vortex} or~\ref{lem:completion:marked-vortex}) decomposes every
divisible completion host (physically injective in the marked case) that is close to the random completion
subgraph $\mathcal B$ and agrees with it on $I\cup J$, except for a divisible subgraph of
$\mathcal B[Z]$, and the terminal absorber lemma
(Lemma~\ref{lem:completion:ordinary-absorbers} or~\ref{lem:completion:marked-absorbers}) gives one bounded graph
$\mathcal A$ that absorbs every such subgraph. The proof
of the cover-down lemma iterates the cover-down step
(Lemmas~\ref{lem:completion:ordinary-cover-down}
and~\ref{lem:completion:marked-cover-down}) along the vortex. The step and the two lemmas are proved in
Sections~\ref{sec:completion:ordinary-cover-down}--\ref{sec:completion:proof}.

\begin{setting}[Ordinary random completion subgraph on a vortex]
\label{set:completion:ordinary-vortex}
Let $r\ge3$ be an integer, let $\alpha_0>0$, $0<\varrho_*\le1$ and $0<s_*\le1/100$,
and suppose that
\begin{equation}
 0<\beta,\zeta_{\rm rem}\ll\epsilon\ll\alpha_0,\varrho_*,s_*,1/r.
 \label{eq:completion:ordinary-vortex-hierarchy}
\end{equation}
Let $d\ge2$ be an integer and $\chi\in(0,1)$, and let $n,M_{\rm abs},m_*\ge1$ be
integers with $1/n\ll1/M_{\rm abs}\ll1/m_*\ll1/d,\chi,\beta$.
Let $P$ be a simple $D$-regular graph on $V$, where $|V|=n$
and $D\ge(\delta_{C_r}+\alpha_0)n$.
Let $U$ be disjoint from $V$, let
$\varrho:=2|U|/D\in[\varrho_*,1]$, and let $s\in[s_*,1/100]$.
Let $a_u,b_u\ge0$ such that $a_u\le1/8$ and $s+b_u\le1-(1+1/d)a_u$ for all $u\in U$.
Let $((V_i)_{i=0}^\ell,(U_i)_{i=0}^\ell)$ be a
$(\beta,\epsilon,\varrho_*,m_*)$-vortex for $(P,U)$. Here $\ell\ge1$, as
$|V_\ell|<m_*\le n$. Let
\begin{equation*}
 I:=V_1,\qquad J:=U_1,\qquad Z:=V_\ell\cup U_\ell,
\end{equation*}
so that $Z\subseteq I\cup J$. Let $\pi$ be a permutation of $V$ such that $L_\pi>10d$ and
$\pi(V_i)=V_i$ for every $0\le i\le\ell$.
Let $\mathcal B$ be the ordinary random completion subgraph on $(P,V,U,\pi)$
with parameters $\varrho,s,d,(a_u),(b_u)$.
\end{setting}

\begin{lemma}[Ordinary cover-down]
\label{lem:completion:ordinary-vortex}
In Setting~\ref{set:completion:ordinary-vortex}, with probability at least $1-\chi$
the following holds. Every $r$-wheel-divisible ordinary completion host $\mathcal Q$ on
$(P,V,U,\pi)$ with separation parameter $d$ such that
\begin{equation}
 \mathcal Q[I\cup J]=\mathcal B[I\cup J]\qquad\text{and}\qquad
 \Delta_*(\mathcal Q\triangle\mathcal B)\le\zeta_{\rm rem}n
 \label{eq:completion:ordinary-vortex:input}
\end{equation}
contains an $r$-wheel-divisible extended subgraph $L\subseteq\mathcal B[Z]$ such that
$\mathcal Q-L$ has an $r$-wheel decomposition.
\end{lemma}

\begin{lemma}[Ordinary terminal absorbers]
\label{lem:completion:ordinary-absorbers}
In Setting~\ref{set:completion:ordinary-vortex}, with probability at least
$1-n^{-12}$ there is an extended subgraph
$\mathcal A\subseteq\mathcal B$ with $|V(\mathcal A)|\le M_{\rm abs}$ and
$\mathcal A[I\cup J]=\varnothing$ such that $\mathcal A\cup L$ has an $r$-wheel
decomposition for every $r$-wheel-divisible extended subgraph
$L\subseteq\mathcal B[Z]$, including $L=\varnothing$.
\end{lemma}

\begin{proof}[Proof of Proposition~\ref{prop:completion:ordinary-construction}]
By \eqref{eq:completion:ordinary-input-hierarchy}, we may choose $\beta$ such that
\eqref{eq:completion:ordinary-vortex-hierarchy} holds. Given $d$,
$L_0$ and $\chi$, set $h:=\max\{10d,L_0\}+1$, and choose integers $m_*$,
$M_{\rm abs}$ and $n_{\rm comp}\ge m_*$ such that
$1/n\ll1/M_{\rm abs}\ll1/m_*\ll1/d,\chi,\beta$ for every $n\ge n_{\rm comp}$. Here the hierarchies are those of
Lemmas~\ref{lem:completion:ordinary-vortex}
and~\ref{lem:completion:ordinary-absorbers}, and we also take $m_*$ to be at least
$2h/((1-\epsilon)\epsilon)$ and at least the integer $m_0$ of
Lemma~\ref{lem:writing:nested-pairs} for $\beta$, $\varrho_*$ and $\epsilon$.

Let $P$, $U$, $\varrho$, $s$ and $(a_u,b_u)_{u\in U}$ be as in the proposition.
As $n\ge m_*\ge m_0$, Lemma~\ref{lem:writing:nested-pairs} gives a
$(\beta,\epsilon,\varrho_*,m_*)$-vortex $((V_i)_{i=0}^\ell,(U_i)_{i=0}^\ell)$ for
$(P,U)$. Let $I$, $J$ and $Z$ be as in Setting~\ref{set:completion:ordinary-vortex}.
Then $|I|=\lfloor\epsilon n\rfloor$ and $|J|=\lfloor\epsilon|U|\rfloor$ by (V1) and (V2)
of Definition~\ref{gls:vortex}. By (V1), every set $V_i\setminus V_{i+1}$ with
$i<\ell$ and the set $V_\ell$ have at least $(1-\epsilon)\epsilon m_*/2\ge h$ elements.
So Lemma~\ref{lem:writing:shell-permutation} gives a permutation $\pi$ of $V$ with
$\pi(V_i)=V_i$ for every $0\le i\le\ell$, all of whose cycles have length at least
$h>\max\{10d,L_0\}$. In particular $\pi(I)=I$. The sets $I$ and $J$ and the
permutation $\pi$ are fixed before sampling.

Let $\mathcal B$ be the ordinary random completion subgraph of the proposition. We are now in
Setting~\ref{set:completion:ordinary-vortex}. With probability at least
$1-\chi-n^{-12}$, the conclusions of the cover-down and terminal absorber lemmas
(Lemmas~\ref{lem:completion:ordinary-vortex} and~\ref{lem:completion:ordinary-absorbers}) both hold. Fix such an outcome, and
let $\mathcal A$ be as in Lemma~\ref{lem:completion:ordinary-absorbers}. Then
$|V(\mathcal A)|\le M_{\rm abs}$ and $\mathcal A[I\cup J]=\varnothing$, and
$\mathcal A$ is fixed before $\mathcal R$ is chosen.

Let $\mathcal R$ be an ordinary $r$-wheel-divisible completion host
on $(P,V,U,\pi)$ with separation parameter $d$ satisfying
\eqref{item:completion:perturbation:ordinary}, and set
$\mathcal Q:=\mathcal R-\mathcal A$.
Lemma~\ref{lem:completion:ordinary-absorbers}, applied with $L=\varnothing$,
gives an $r$-wheel decomposition of $\mathcal A$. Hence $\mathcal Q$ is
$r$-wheel-divisible. As an extended subgraph of $\mathcal R$, it is an ordinary
completion host on $(P,V,U,\pi)$ with separation parameter $d$. By \eqref{item:completion:perturbation:ordinary},
$\Delta_*(\mathcal Q\triangle\mathcal B)\le\zeta_{\rm rem}n$, and
$\mathcal Q[I\cup J]=\mathcal B[I\cup J]$ as $\mathcal A[I\cup J]=\varnothing$. So
Lemma~\ref{lem:completion:ordinary-vortex} gives an $r$-wheel-divisible
extended subgraph $L\subseteq\mathcal B[Z]$ such that $\mathcal Q-L$ has
an $r$-wheel decomposition, and
Lemma~\ref{lem:completion:ordinary-absorbers} gives one of $\mathcal A\cup L$.
Together these decompose $\mathcal R$.
\end{proof}

\begin{setting}[Marked random completion subgraph on a vortex]
\label{set:completion:marked-vortex}
Let $c\ge8$ be an integer, let $\alpha_0>0$, $0<\varrho_*\le1$ and $0<s_*\le1/100$,
and suppose that
\begin{equation}
 0<\beta,\zeta_{\rm rem}\ll\epsilon\ll\alpha_0,\varrho_*,s_*,1/c.
 \label{eq:completion:marked-vortex-hierarchy}
\end{equation}
Let $d\ge2$ be an integer and $\chi\in(0,1)$, and let $n,M_{\rm abs},m_*\ge1$ be
integers with $1/n\ll1/M_{\rm abs}\ll1/m_*\ll1/d,\chi,\beta$.
Let $P$ be a simple $D$-regular graph on $V$, where $|V|=n$
and $D\ge(1/2+\alpha_0)n$.
Let $U$ be disjoint from $V$, let
$\varrho:=2|U|/D\in[\varrho_*,1]$, and let $s\in[s_*,1/100]$.
Let $t:=s/(c-1)$ and let $a_u,b_u\ge0$ such that $t+a_u\le1/8$ and $s+b_u\le1-(1+1/d)(t+a_u)$ for all $u\in U$.
Let $((V_i)_{i=0}^\ell,(U_i)_{i=0}^\ell)$ be a
$(\beta,\epsilon,\varrho_*,m_*)$-vortex for $(P,U)$. Here $\ell\ge1$, as
$|V_\ell|<m_*\le n$. Let
\begin{equation*}
 I:=V_1,\qquad J:=U_1,\qquad Z:=V_\ell\cup U_\ell,
\end{equation*}
so that $Z\subseteq I\cup J$. Let $\pi$ be a permutation of $V$ such that $L_\pi>10d$ and
$\pi(V_i)=V_i$ for every $0\le i\le\ell$.
Let $\mathcal B$ be the marked random completion subgraph on $(P,V,U,\pi)$
with parameters $c,\varrho,s,d,(a_u),(b_u)$.
\end{setting}

\begin{lemma}[Marked cover-down]
\label{lem:completion:marked-vortex}
There is an integer $c_0\ge8$, depending only on $\alpha_0$, $\varrho_*$ and $s_*$, such
that the following holds in Setting~\ref{set:completion:marked-vortex} whenever
$c\ge c_0$. With probability at least $1-\chi$, every physically injective, marked
$c$-wheel-divisible completion host $\mathcal Q$ on $(P,V,U,\pi)$ with separation
parameter $d$ such that
\begin{equation}
 \mathcal Q[I\cup J]=\mathcal B[I\cup J]\qquad\text{and}\qquad
 \Delta_*(\mathcal Q\triangle\mathcal B)\le\zeta_{\rm rem}n
 \label{eq:completion:marked-vortex:input}
\end{equation}
contains a marked $c$-wheel-divisible typed extended subgraph $L\subseteq\mathcal B[Z]$
such that $\mathcal Q-L$ has a marked $c$-wheel decomposition.
\end{lemma}

\begin{lemma}[Marked terminal absorbers]
\label{lem:completion:marked-absorbers}
There is an integer $c_0\ge8$, depending only on $\alpha_0$, $\varrho_*$ and $s_*$, such
that the following holds in Setting~\ref{set:completion:marked-vortex} whenever
$c\ge c_0$. With probability at least
$1-n^{-12}$ there is a typed extended subgraph
$\mathcal A\subseteq\mathcal B$ with $|V(\mathcal A)|\le M_{\rm abs}$ and
$\mathcal A[I\cup J]=\varnothing$ such that $\mathcal A\cup L$ has a marked
$c$-wheel decomposition for every marked $c$-wheel-divisible typed extended subgraph
$L\subseteq\mathcal B[Z]$, including $L=\varnothing$.
\end{lemma}

\begin{proof}[Proof of Proposition~\ref{prop:completion:marked-construction}]
Let $c_0$ be an integer for which Lemmas~\ref{lem:completion:marked-vortex}
and~\ref{lem:completion:marked-absorbers} both hold, and let $c\ge c_0$.
By \eqref{eq:completion:marked-input-hierarchy}, we may choose $\beta$ such that
\eqref{eq:completion:marked-vortex-hierarchy} holds. Given $d$,
$L_0$ and $\chi$, set $h:=\max\{10d,L_0\}+1$, and choose integers $m_*$,
$M_{\rm abs}$ and $n_{\rm comp}\ge m_*$ such that
$1/n\ll1/M_{\rm abs}\ll1/m_*\ll1/d,\chi,\beta$ for every $n\ge n_{\rm comp}$. Here the hierarchies are those of
Lemmas~\ref{lem:completion:marked-vortex}
and~\ref{lem:completion:marked-absorbers}, and we also take $m_*$ to be at least
$2h/((1-\epsilon)\epsilon)$ and at least the integer $m_0$ of
Lemma~\ref{lem:writing:nested-pairs} for $\beta$, $\varrho_*$ and $\epsilon$.

Let $P$, $U$, $\varrho$, $s$ and $(a_u,b_u)_{u\in U}$ be as in the proposition.
As $n\ge m_*\ge m_0$, Lemma~\ref{lem:writing:nested-pairs} gives a
$(\beta,\epsilon,\varrho_*,m_*)$-vortex $((V_i)_{i=0}^\ell,(U_i)_{i=0}^\ell)$ for
$(P,U)$. Let $I$, $J$ and $Z$ be as in Setting~\ref{set:completion:marked-vortex}.
Then $|I|=\lfloor\epsilon n\rfloor$ and $|J|=\lfloor\epsilon|U|\rfloor$ by (V1) and (V2)
of Definition~\ref{gls:vortex}. By (V1), every set $V_i\setminus V_{i+1}$ with
$i<\ell$ and the set $V_\ell$ have at least $(1-\epsilon)\epsilon m_*/2\ge h$ elements.
So Lemma~\ref{lem:writing:shell-permutation} gives a permutation $\pi$ of $V$ with
$\pi(V_i)=V_i$ for every $0\le i\le\ell$, all of whose cycles have length at least
$h>\max\{10d,L_0\}$. In particular $\pi(I)=I$. The sets $I$ and $J$ and the
permutation $\pi$ are fixed before sampling.

Let $\mathcal B$ be the marked random completion subgraph of the proposition. We are now in
Setting~\ref{set:completion:marked-vortex}. With probability at least
$1-\chi-n^{-12}$, the conclusions of the cover-down and terminal absorber lemmas
(Lemmas~\ref{lem:completion:marked-vortex} and~\ref{lem:completion:marked-absorbers}) both hold. Fix such an outcome, and
let $\mathcal A$ be as in Lemma~\ref{lem:completion:marked-absorbers}. Then
$|V(\mathcal A)|\le M_{\rm abs}$ and $\mathcal A[I\cup J]=\varnothing$, and
$\mathcal A$ is fixed before $\mathcal R$ is chosen.

Let $\mathcal R$ be a physically injective, marked $c$-wheel-divisible completion host
on $(P,V,U,\pi)$ with separation parameter $d$ satisfying
\eqref{item:completion:perturbation:marked}, and set
$\mathcal Q:=\mathcal R-\mathcal A$.
Lemma~\ref{lem:completion:marked-absorbers}, applied with $L=\varnothing$,
gives a marked $c$-wheel decomposition of $\mathcal A$. Hence $\mathcal Q$ is
marked $c$-wheel-divisible. As a typed extended subgraph of $\mathcal R$, it is a physically injective marked
completion host on $(P,V,U,\pi)$ with separation parameter $d$. By \eqref{item:completion:perturbation:marked},
$\Delta_*(\mathcal Q\triangle\mathcal B)\le\zeta_{\rm rem}n$, and
$\mathcal Q[I\cup J]=\mathcal B[I\cup J]$ as $\mathcal A[I\cup J]=\varnothing$. So
Lemma~\ref{lem:completion:marked-vortex} gives a marked $c$-wheel-divisible
typed extended subgraph $L\subseteq\mathcal B[Z]$ such that $\mathcal Q-L$ has
a marked $c$-wheel decomposition, and
Lemma~\ref{lem:completion:marked-absorbers} gives one of $\mathcal A\cup L$.
Together these decompose $\mathcal R$.
\end{proof}

\section{The ordinary cover-down step}
\label{sec:completion:ordinary-cover-down}
This section proves the cover-down step for ordinary wheels,
Lemma~\ref{lem:completion:ordinary-cover-down}, from four lemmas whose proofs are in
Section~\ref{subsec:completion:ordinary-proofs}. The proof of
Lemma~\ref{lem:completion:ordinary-vortex} applies the step once at each level of the
vortex except the last. The step concerns three nested pairs
$(V,U)\supseteq(I,J)\supseteq(T,W)$ of rim-vertex and hub sets. In the iteration the
first two are consecutive levels of the vortex, and the third is the next level, or the
empty pair at the last step.

\begin{setting}[One ordinary cover-down step]
\label{set:completion:ordinary-step}
Let $r\ge3$ be an integer, let $0<\alpha_0<1/2$, $0<\varrho_*\le1$ and
$0<s_*\le1/100$, and suppose that
\begin{equation}
 0<\delta\ll\sigma\ll\gamma\ll\epsilon\ll\alpha_0,\varrho_*,s_*,1/r.
 \label{eq:completion:ordinary-step-hierarchy}
\end{equation}
Let $d\ge2$ and $N\ge1$ be integers with $1/N\ll1/d,\delta$.
Let $P$ be a simple graph on $V$, where $|V|=N$, let $U$ be disjoint from $V$, and let
$T\subseteq I\subseteq V$ and $W\subseteq J\subseteq U$. Write $M:=|U|$ and $m:=|I|$.
Let $\varrho\in[\varrho_*,1]$ and $s\in[s_*,1/100]$, and let $a_u,b_u\ge0$ such that
$a_u\le1/8$ and $s+b_u\le1-(1+1/d)a_u$ for all $u\in U$. Let $\pi$ be a permutation of
$V$ such that $L_\pi>10d$, $\pi(I)=I$ and $\pi(T)=T$. Assume that
\begin{equation}
 \varrho_*N/8\le M\le N,\qquad \epsilon N/2\le m\le\epsilon N,\qquad
 \varrho_*m/8\le|J|\le m,\qquad |T|+|W|\le2\epsilon m,
 \label{eq:protected:geometry:ordinary}
\end{equation}
and that every $v\in V$ satisfies
\begin{equation}
\begin{gathered}
 d_P(v)=2M/\varrho\pm\delta N,\qquad
 d_P(v;I)=2|J|/\varrho\pm\delta m,\qquad
 d_P(v;T)=2|W|/\varrho\pm\delta m,\\
 d_P(v)\ge(\delta_{C_r}+\alpha_0/2)N,\qquad
 d_P(v;I)\ge(\delta_{C_r}+\alpha_0/2)m.
\end{gathered}
 \label{eq:family:protected-profiles:ordinary}
\end{equation}
Let $\mathcal B$ be the ordinary random completion subgraph on $(P,V,U,\pi)$ with parameters
$\varrho,s,d,(a_u),(b_u)$.
\end{setting}

For\phantomsection\label{gls:star-of-a-vertex-hub-pair} a set $D$ of edges, arcs and spokes,
typed or untyped, and $X\subseteq V\cup U$, the \emph{star} of $X$ in $D$ is
\begin{equation*}
\operatorname{star}(D;X):=\{e\in D:
       \text{at least one auxiliary endpoint of $e$ lies in }X\},
\end{equation*}
a subset of $D$. As in
Definition~\ref{gls:auxiliary-endpoints-and-arcs}, the auxiliary endpoints of $(x\to y,j)$ and
$(xu,j)$ are $x,y$ and $x,u$, also when $j=K$. If $\pi(X\cap V)=X\cap V$, the
same subset is obtained using physical endpoints. For an extended graph
$\mathcal Q$, $\operatorname{star}(\mathcal Q;X)$ means $\operatorname{star}(E(\mathcal Q);X)$.

\begin{lemma}[Ordinary cover-down step]
\label{lem:completion:ordinary-cover-down}
In Setting~\ref{set:completion:ordinary-step}, with probability at least $1-N^{-1/2}$
the following holds. Let $\mathcal R$ be an $r$-wheel-divisible ordinary completion host
on $(P,V,U,\pi)$ with separation parameter $d$ such that
\begin{equation}
 \Delta_*(\mathcal R\triangle\mathcal B)\le\gamma N,\qquad
 \Delta_*\bigl(\operatorname{star}(\mathcal R\triangle\mathcal B;I\cup J)\bigr)\le\sigma N,
 \qquad \mathcal R[I\cup J]=\mathcal B[I\cup J].
 \label{eq:completion:ordinary-step:close}
\end{equation}
Then there are a packing $\mathcal P$ of ordinary $r$-wheels in $\mathcal R$ and an
$r$-wheel-divisible extended subgraph $\mathcal R'\subseteq\mathcal R[I\cup J]$ on
$(I,J)$ such that
$E(\mathcal R')=E(\mathcal R)\setminus\bigcup_{W(C,u)\in\mathcal P}E(W(C,u))$ and
\begin{equation}
 \Delta_*(\mathcal R[I\cup J]-\mathcal R')\le\gamma m,\qquad
 \Delta_*\bigl(\operatorname{star}(\mathcal R[I\cup J]-\mathcal R';T\cup W)\bigr)\le\sigma m,
 \qquad \mathcal R'[T\cup W]=\mathcal R[T\cup W].
 \label{eq:family:protected-output:ordinary}
\end{equation}
\end{lemma}

In \eqref{eq:completion:ordinary-step:close} and
\eqref{eq:family:protected-output:ordinary} the stars select the rim edges and
spokes with an endpoint in $I\cup J$ and in $T\cup W$, respectively. By
\eqref{eq:family:protected-output:ordinary} and
$\mathcal R[I\cup J]=\mathcal B[I\cup J]$, the remainder $\mathcal R'$ satisfies
\eqref{eq:completion:ordinary-step:close} one level deeper, with $(I,J)$, $(T,W)$,
$m$ and $\mathcal B[I\cup J]$ playing the roles of $(V,U)$, $(I,J)$, $N$ and $\mathcal B$.

\subsection{Plan of the proof}
\label{subsec:completion:ordinary-plan}
The proof uses four lemmas on the ordinary completion hosts $\mathcal R$ satisfying
\eqref{eq:completion:ordinary-step:close}
(Lemmas~\ref{lem:completion:ordinary-near:balance}--\ref{lem:completion:ordinary-near:packing}
below), which are proved in Section~\ref{subsec:completion:ordinary-proofs}. With high
probability their estimates hold for $\mathcal B$ in a stronger form
(Sections~\ref{subsec:completion:reference-estimates}
and~\ref{subsec:completion:ordinary-proofs}), and
Section~\ref{subsec:completion:ordinary-comparisons} shows that they change little when
few rim edges and spokes are changed at each vertex and hub. The bounds on the restricted
balances in Lemma~\ref{lem:completion:ordinary-near:balance} are smaller, and come from the
second bound and the equality in \eqref{eq:completion:ordinary-step:close} instead. Given these lemmas,
Section~\ref{subsec:completion:ordinary-packing} constructs the packing in four claims.

The first claim chooses a sparse subgraph of $\mathcal R[I\cup J]$, without edges inside $T\cup W$, whose removal leaves $\mathcal R[I\cup J]$
$r$-wheel-divisible. The second covers the edges of this subgraph at $T\cup W$ and all
edges between $T\cup W$ and the outside of $I\cup J$, using no other edges
inside $I\cup J$.
The remaining edges with an endpoint outside $I\cup J$ are covered in the third claim as in the
cover-down lemma of the third author's
thesis~\cite[Lemma~2.7.1]{Oviedo2024Thesis}, with reservoirs of crossing rim edges and
of crossing spokes, whereas the reservoir in~\cite[Lemma~3.8]{BarberEtAl2020Minimalist}
consists of crossing edges of a single graph. The thesis assumes large $r$, rim
degrees close to a common value of at least $(1/2+\alpha)|V|$ and a nearly
complete spoke graph, and its iteration, not its lemma, keeps the pair one level
deeper unchanged. Here $\mathcal R$ has small density and satisfies estimates relative to
$P$, any $r\ge3$ is allowed, the cycle factors
come from labeled absorbers through Lemma~\ref{lem:simp:profile-factor}, and Lemma~\ref{lem:completion:ordinary-cover-down} itself leaves $\mathcal R[T\cup W]$
unchanged and gives the bound $\sigma m$ at $T\cup W$ in
\eqref{eq:family:protected-output:ordinary}. The fourth claim checks the conclusions.

\paragraph{Notation and constants for the proof.}
Throughout the proof, $R_{\mathcal R}$ and $H_{\mathcal R}$ denote the rim and spoke
graphs of an ordinary completion host $\mathcal R$.
For\phantomsection\label{gls:restricted-balance-differences} an ordinary completion host $\mathcal Q$ with rim and spoke graphs $R,H$,
and for $A\subseteq V$, $B\subseteq U$ and $v\in V$, the \emph{restricted balance difference} is
$b_{\mathcal Q}^{A,B}(v):=d_R(v;A)-2d_H(v;B)$. Set $q:=\varrho s$ and
$P_{\rm el}:=P-E(F_{\pi,\le3d})$, and write $V':=V\setminus T$, $U':=U\setminus W$,
$I':=I\setminus T$, $J':=J\setminus W$ and $n':=|V'|$.
Neighborhoods and cycle loads are estimated on two domains $(A,B;X,Y)$. Here we count
neighbors in $A$ (rim vertices) or $B$ (hubs) of roots in $X$ and $Y$:
\begin{equation}
\begin{array}{l|cc}
 &\text{rim vertices and hubs }(A,B)&\text{vertex and hub roots in }(X,Y)\\\hline
 \text{whole graph}&(V,U)&(V,U)\\
 \text{boundary extensions}&(I',J')&(V',U')
\end{array}
\label{eq:completion:ordinary-local-domains}
\end{equation}
For example, in the second row we count the neighbors in $I'$ of
each hub $u\in U'$, including hubs outside $J'$. The first domain serves the
wheels meeting $T\cup W$, and the second serves the covering of the remaining
edges with an endpoint outside $I\cup J$. The counts
\eqref{eq:completion:ordinary-neighbourhoods} and the loads
\eqref{eq:protected:ordinary-local-loads} and \eqref{eq:protected:ordinary-triangle-loads}
are used for the hub and, for $r=3$, triangle factors
(Lemmas~\ref{lem:new:bernoulli-factor}, \ref{lem:completion:ordinary-local-factor}
and~\ref{lem:completion:triangle-endpoint-factor}), and the counts also for the
endpoint assignments and path extensions
(Theorem~\ref{thm:new:fresh-candidacy} and Lemmas~\ref{lem:new:cuts-from-codegrees},
\ref{lem:pr:ordinary-endpoints} and~\ref{lem:completion:local-extensions}).

Set $\alpha:=\alpha_0/40$. The lemmas below involve an integer $k$ and a constant
$\omega_{\rm est}>0$, which depend only on $r$, $\alpha_0$, $\varrho_*$ and $s_*$ and
are specified at the beginning of Section~\ref{subsec:completion:ordinary-proofs}.
Apart from these lemmas, this section uses that $k\ge\max\{r+2,m_0(r,\alpha/4)\}$, with
$m_0$ from Lemma~\ref{lem:four:edge-isolator}, and that
$\omega_{\rm est}\le\varrho_*/8$. We choose constants $\delta_{\rm bal}$,
$\eta_{\rm bal}$ and $\varepsilon_*$ with
\begin{equation}
 \delta\ll\delta_{\rm bal}\ll\sigma\ll\eta_{\rm bal}\ll\gamma\ll\epsilon\ll\varepsilon_*
 \ll\omega_{\rm est},1/k,\alpha_0,\varrho_*,s_*,1/r.
 \label{eq:completion:ordinary-near-hierarchy}
\end{equation}
\begin{lemma}
\label{lem:completion:ordinary-near:balance}
In Setting~\ref{set:completion:ordinary-step}, there is an orientation of $P_{\rm el}$
such that with probability at least $1-N^{-1/2}/4$ every ordinary completion host
$\mathcal R$ on $(P,V,U,\pi)$ with separation parameter $d$ satisfying
\eqref{eq:completion:ordinary-step:close} has the following properties.
\begin{enumerate}[label=\textup{(\roman*)}]
\item The restricted balance differences of $\mathcal R$ satisfy
\begin{equation}
\begin{aligned}
 \max\{|b_{\mathcal R}^{I,J}(v)|,|b_{\mathcal R}^{T,W}(v)|\}&\le\eta_{\rm bal}m &&(v\in V),\\
 \max\{|b_{\mathcal R}^{I,J}(v)|,|b_{\mathcal R}^{T,W}(v)|\}&\le\delta_{\rm bal}m &&(v\in I).
\end{aligned}
\label{eq:protected:ordinary-reference-errors}
\end{equation}
\item Let $R^\to[A]$ be the bipartite representation of the orientation restricted to
$R_{\mathcal R}[A]$. The following graphs satisfy the large-cut
condition~\eqref{eq:cuts:large} with the stated parameters:
\begin{equation}
\begin{array}{c|c|c}
 \text{graphs}&\text{parts}&\text{parameters}\\\hline
 H_{\mathcal R}[V',U'],\ R^\to[V']&(V',U'),\ (V'_{\rm out},V'_{\rm in})&(\omega_{\rm est},4\omega_{\rm est})\\
 H_{\mathcal R}[I,J],\ R^\to[I]&(I,J),\ (I_{\rm out},I_{\rm in})&(\omega_{\rm est},2\omega_{\rm est})
\end{array}
\label{eq:protected:ordinary-cut-data}
\end{equation}
\end{enumerate}
\end{lemma}

\begin{lemma}
\label{lem:completion:ordinary-near:nbhd}
In Setting~\ref{set:completion:ordinary-step}, with probability at least
$1-N^{-1/2}/4$ every $\mathcal R$ as in
Lemma~\ref{lem:completion:ordinary-near:balance} has the following property on both
domains $(A,B;X,Y)$ in \eqref{eq:completion:ordinary-local-domains}. Set $a:=|A|$, and
let $k_3:=4$, $k_4:=3$ and $k_r:=2$ for $r\ge5$, as in
Theorem~\ref{thm:new:ordinary-relative-absorber}. Then
\begin{equation}
\begin{aligned}
 |A\cap N_{R_{\mathcal R}}(S)\cap N_{H_{\mathcal R}}(J_0)|&=q^{|S|}s^{|J_0|}|A\cap N_{P_{\rm el}}(S)|\pm\varepsilon_*a,\\
 |B\cap N_{H_{\mathcal R}}(S)|&=s^{|S|}|B|\pm\varepsilon_*|B|,
\end{aligned}
\label{eq:completion:ordinary-neighbourhoods}
\end{equation}
where the first bound holds for $S\subseteq X$, $|S|\le k_r$,
$J_0\subseteq Y$, $|J_0|\le2$, and the second for every $(3d,\pi)$-separated
set $S\subseteq X$ of size at most $r+6$.
\end{lemma}

\begin{lemma}
\label{lem:completion:ordinary-near:local}
In Setting~\ref{set:completion:ordinary-step}, for each of the two domains $(A,B;X,Y)$
in \eqref{eq:completion:ordinary-local-domains}, set $a:=|A|$ and
$D_A:=2|B|/\varrho$. There are fractional $C_r$-decompositions $\lambda_A$ of $P[A]$
with $\omega_{\rm est}a^{2-r}\le\lambda_A(C)\le\omega_{\rm est}^{-1}a^{2-r}$ and, when
$r=3$, perfect fractional matchings $\lambda_{A,x}$ of $P[N_P(x;A)]$ for $x\in X$ with
$\omega_{\rm est}/a\le\lambda_{A,x}(e)\le\omega_{\rm est}^{-1}/a$, such that with
probability at least $1-N^{-1/2}/4$ every $\mathcal R$ as in
Lemma~\ref{lem:completion:ordinary-near:balance} has the following properties on both
domains.
\begin{enumerate}[label=\textup{(\roman*)}]
\item For $v\in A$ and $u\in Y$, let
$Z^A_{v,\{u\}}(\mathcal R):=Z_{v,\{u\}}\bigl(R_{\mathcal R}[A],H_{\mathcal R}[A,Y];\phi_{\{u\}}\bigr)$
be the potential vertex load \eqref{eq:loads:ordinary-neighbourhood}, with $Y$, $P[A]$, $F_{\pi,\le3d}[A]$
and $\lambda_A$ playing the roles of $U$, $P$, $F$ and $\lambda$ and with the coefficients
$\phi_{\{u\}}$ of \eqref{eq:loads:ordinary-coefficients}, and let $\ell_v^A$ be the target
$\ell_v$ there. Then
\begin{equation}
 Z^A_{v,\{u\}}(\mathcal R)=\ell^A_v\pm\varepsilon_*\qquad(v\in A,\ u\in Y).
 \label{eq:protected:ordinary-local-loads}
\end{equation}
\item Let $r=3$ and $x\in X$. With $P_x^{\rm el}=N_P(x;A)\setminus N_{F_{\pi,\le3d}}(x)$ and
$\mathcal E_x=E(P[P_x^{\rm el}])\setminus E(F_{\pi,\le3d})$, let $Z_{x,v}$ and $Z_{x,u}$ be the potential
endpoint loads \eqref{eq:loads:triangular-endpoints} in $\mathcal R[A\cup\{x\}\cup B]$ with
$\phi_x(u,v,w):=\lambda_{A,x}(vw)/(|B|q^2s^3)$. Then
\begin{equation}
 Z_{x,v}=m_{x,v}\pm\varepsilon_*\quad(v\in P_x^{\rm el}),\qquad
 Z_{x,u}=m_{x,u}\pm\varepsilon_*\quad(u\in B),
 \label{eq:protected:ordinary-triangle-loads}
\end{equation}
where $m_{x,v}:=\sum_{w:\,vw\in\mathcal E_x}\lambda_{A,x}(vw)$ and
$m_{x,u}:=\frac{q}{|B|s}\sum_{vw\in\mathcal E_x}\lambda_{A,x}(vw)$, each unordered edge
counted once.
\end{enumerate}
\end{lemma}

\begin{lemma}
\label{lem:completion:ordinary-near:packing}
In Setting~\ref{set:completion:ordinary-step}, let $\mathcal W_r(P[V'];F_{\pi,\le3d}[V'])$ consist of the
ordinary $r$-wheels with hubs in $U'$, rim edges in $P[V']$ and $(3d,\pi)$-separated rim
vertices. There is a weighting $w_0:\mathcal W_r(P[V'];F_{\pi,\le3d}[V'])\to\mathbb R_{>0}$ with
\begin{equation}
 \omega_{\rm est}(n')^{1-r}\le w_0(W(C,u))\le\omega_{\rm est}^{-1}(n')^{1-r}
 \quad(W(C,u)\in\mathcal W_r(P[V'];F_{\pi,\le3d}[V'])),
 \label{eq:completion:ordinary-weight-bounds}
\end{equation}
such that with probability at least $1-N^{-1/2}/4$ every $\mathcal R$ as in
Lemma~\ref{lem:completion:ordinary-near:balance} satisfies the bounds
\eqref{eq:protected:ordinary-full-data} below. There,
$\widehat L_e$, $\widehat I_e$ and $\widehat T_{v,u,u'}$ are the potential sums
\eqref{eq:loads:ordinary-potential-seed}--\eqref{eq:loads:ordinary-potential-transfers}
in $\mathcal R[V'\cup U']$, with the present $k$, $\alpha$ and $w_0$ and with the
following objects and parameters.
\begin{center}
\begin{tabular}{r|ccccc}
object/parameter & $V'$ & $U'$ & $P[V']$ & $F_{\pi,\le3d}[V']$ & $\delta_{C_r}$\\\hline
playing the role of & $V$ & $U$ & $P$ & $F$ & $\vartheta$
\end{tabular}
\end{center}
\begin{equation}
\begin{gathered}
 d_{H_{\mathcal R}}(v;U')\ge4\omega_{\rm est} n'\quad(v\in V'),\qquad
 \widehat L_e=1\pm \varepsilon_*
 \quad(e\in E(P_{\rm el}[V'])\mathbin{\dot\cup}(V'\times U')),\\
 \widehat I_e\ge4\omega_{\rm est}
 \quad(e\in E(P_{\rm el}[V'])),\qquad
 \widehat T_{v,u,u'}\ge4\omega_{\rm est}
 \quad(v\in V',\ u\ne u'\in U').
\end{gathered}
\label{eq:protected:ordinary-full-data}
\end{equation}
\end{lemma}

In Lemmas~\ref{lem:completion:ordinary-near:balance}--\ref{lem:completion:ordinary-near:packing},
the orientation and the weightings do not depend on the random completion subgraph,
and the roots range over all the indicated vertices and hubs, also when a root edge or
spoke is absent.

\subsection{Stability under edge changes}
\label{subsec:completion:ordinary-comparisons}
We now bound how much the quantities in
Lemmas~\ref{lem:completion:ordinary-near:balance}--\ref{lem:completion:ordinary-near:packing}
can change when rim
edges and spokes are added or removed. Section~\ref{subsec:completion:ordinary-proofs} uses
these bounds to carry the estimates from the random completion subgraph to the completion hosts close
to it, and the packing in Section~\ref{subsec:completion:ordinary-packing} uses them after its first
packings. The local loads of
Lemma~\ref{lem:completion:ordinary-near:local} use fixed cycle weights and, when
$r=3$, fractional matchings, and the packing sums of
Lemma~\ref{lem:completion:ordinary-near:packing} use a fixed wheel weighting and fixed
families of sets and configurations. All are weighted sums of products of
edge-membership indicators with the root indicators omitted, given in
\eqref{eq:loads:ordinary-neighbourhood}, \eqref{eq:loads:triangular-endpoints} and
\eqref{eq:loads:ordinary-potential-seed}--\eqref{eq:loads:ordinary-potential-transfers}.

Let $r\ge3$, $k\ge r+2$ and $d\ge2$ be integers, and let $\alpha>0$,
$0<\kappa,q_*\le1$ and $B_{\lambda},B_{\omega}>0$.
Let $\mathcal Q=(R,H)$ and
$\widetilde{\mathcal Q}=(\widetilde R,\widetilde H)$ be ordinary
extended graphs on the same vertex and hub sets $V,U$, with
$R\cup\widetilde R\subseteq P_{\rm el}$ and
$\Delta_*(\mathcal Q\triangle\widetilde{\mathcal Q})\le u_{\rm ch}$, where
$u_{\rm ch}\ge0$ and, as before,
$P_{\rm el}=P-E(F_{\pi,\le3d})$. Here $\Delta_*$ is the maximum degree
of the graph formed by the changed rim edges and spokes. The inclusion holds
when $\mathcal Q,\widetilde{\mathcal Q}$ lie in completion hosts. We orient both
rim graphs by restriction from a single orientation of $R\cup\widetilde R$,
which in the applications comes from the fixed orientation of $P_{\rm el}$. A\phantomsection\label{gls:local-tuples-and-packing-pairs} \emph{local tuple}
$(A,B;X,Y)$ has $A\subseteq X\subseteq V$ and $B\subseteq Y\subseteq U$, and a
\emph{packing pair} $(A,B)$ has $A\subseteq V$ and $B\subseteq U$.

For each local tuple or packing pair considered below, write
$a:=|A|>0$ and assume $\kappa a/2\le|B|\le2a$.
On a local tuple, both graphs use the same $\lambda_A,D_A,q,s$ and, when $r=3$,
$\lambda_{A,x}$, so that $\ell_v^A$ and $m_{x,v},m_{x,u}$ are the same. On a
packing pair, both use the potential sums of
Lemma~\ref{lem:completion:ordinary-near:packing} with $(A,B)$ in place of $(V',U')$ and
the same coefficient $w_0(W(C,u))$ for every $u\in B$ and every $C\in\mathcal C_r(P[A])$ with a $(3d,\pi)$-separated vertex set.
On a local tuple, assume also $D_A\ge\kappa a$, $q,s\in[q_*,1]$
and $\lambda_A(C)\le B_{\lambda}a^{2-r}$, together with
$\lambda_{A,x}(e)\le B_{\lambda}/a$ when $r=3$.
On a packing pair, assume $w_0(W(C,u))\le B_{\omega}a^{1-r}$ for every $u\in B$ and every $(3d,\pi)$-separated $C\in\mathcal C_r(P[A])$.
The roots range over the sets specified in
Lemmas~\ref{lem:completion:ordinary-near:nbhd} and~\ref{lem:completion:ordinary-near:local} on a local tuple and over the
potential roots in Lemma~\ref{lem:completion:ordinary-near:packing} on a packing pair,
including roots whose corresponding edges are absent. With these root ranges,
there is a constant
$C_{\rm ch}=C_{\rm ch}^{\rm ord}(r,k,\kappa,q_*,B_{\lambda},B_{\omega})$, given in
\eqref{eq:completion:ordinary-change-constant}, for which
\begin{equation}
\begin{array}{c|c}
 \text{quantity being compared}&\text{bound on the change}\\\hline
 Z^A_{v,\{u\}},\ Z_{x,v},\ Z_{x,u},\ \widehat L_e,\ \widehat I_e,\ \widehat T_{v,u,u'}&C_{\rm ch}u_{\rm ch}/a\\
 \text{neighborhood counts divided by }a\text{ or }|B|&C_{\rm ch}u_{\rm ch}/a\\
 \text{degrees and restricted balance differences divided by }a&C_{\rm ch}u_{\rm ch}/a\\
 \text{loss in the large-cut coefficient}&C_{\rm ch}u_{\rm ch}/a
\end{array}
\label{eq:completion:ordinary-comparison-summary}
\end{equation}
Neighborhood counts over $A$ and $B$ are divided by $a$ and $|B|$,
respectively, and their roots include vertex roots in $X\setminus A$ and hub
roots in $Y\setminus B$. The weighted sums in the first row already include their
normalizations. On a local tuple, every
indicator in the loads and neighborhood counts is of a rim edge or spoke with
an endpoint in $A\cup B$. So their bounds also hold with $u_{\rm ch}$ replaced by
$\Delta_*(\operatorname{star}(\mathcal Q\triangle\widetilde{\mathcal Q};A\cup B))$,
by the same derivations.

\paragraph{Changes in the weighted sums.}
For $J_0\subseteq Y$ with $1\le|J_0|\le2$, the coefficients
$\phi_{J_0}(C)=2\lambda_A(C)/(D_Aq^rs^{|J_0|(r-1)})$ of
\eqref{eq:loads:ordinary-coefficients} satisfy $\phi_{J_0}(C)\le B_{\rm loc}a^{1-r}$,
where $B_{\rm loc}:=2B_{\lambda}/(\kappa q_*^{3r-2})$.
Let $B_\triangle:=2B_{\lambda}/(\kappa q_*^5)$. When $r=3$, the coefficients
$\phi_x(u,v,w)=\lambda_{A,x}(vw)/(|B|q^2s^3)$ of
Lemma~\ref{lem:completion:ordinary-near:local}, in the loads
\eqref{eq:loads:triangular-endpoints}, satisfy $\phi_x(u,v,w)\le B_\triangle a^{-2}$.
We apply Lemma~\ref{lem:completion:ordinary-estimate-changes} to
$\mathcal Q[A\cup Y],\widetilde{\mathcal Q}[A\cup Y]$, with $Y$, $P[A]$, $F_{\pi,\le3d}[A]$,
$B_{\rm loc}$ and $u_{\rm ch}$ playing the roles of $U$, $P$, $F$, $B_\omega$ and $t$.
When $r=3$, for each $x\in X$, we apply
Lemma~\ref{lem:completion:triangle-load-changes} to
$\mathcal Q[A\cup\{x\}\cup B],\widetilde{\mathcal Q}[A\cup\{x\}\cup B]$, with
$P[A\cup\{x\}]$, $F_{\pi,\le3d}[A\cup\{x\}]$, $B_\triangle$ and $u_{\rm ch}$ playing the roles of
$P$, $F$, $B_\omega$ and $t$.
We apply Lemma~\ref{lem:completion:ordinary-wheel-changes} to
$\mathcal Q[A\cup B],\widetilde{\mathcal Q}[A\cup B]$, with $A$, $B$, $P[A]$, $F_{\pi,\le3d}[A]$,
$\delta_{C_r}$ and $u_{\rm ch}$ playing the roles of $V$, $U$, $P$, $F$,
$\vartheta$ and $t$, and with the weighting $w_0$.
Their hypotheses hold: the rim graphs of the restrictions lie in
$P_{\rm el}[A]$ or $P_{\rm el}[A\cup\{x\}]$, we have $0<|B|\le2a$ and, by
Proposition~\ref{prop:four:lower}, $\delta_{C_r}>0$, and the wheels $W(C,u)$ with these coefficients
form the family $\mathcal W_r(P[A];F_{\pi,\le3d}[A])$ of
Lemma~\ref{lem:completion:ordinary-wheel-changes}, since a set
is $(3d,\pi)$-separated if and only if it is independent in $F_{\pi,\le3d}$.
The three lemmas bound the changes in $Z^A_{v,\{u\}}$, in $Z_{x,v},Z_{x,u}$ and in
$\widehat L_e,\widehat I_e,\widehat T_{v,u,u'}$ by constant multiples of
$u_{\rm ch}/a$.

\paragraph{Neighborhood counts.}
For $S,J_0$ as in \eqref{eq:completion:ordinary-neighbourhoods}, the rim-vertex
counts $|A\cap N_R(S)\cap N_H(J_0)|$ are the sizes of intersections of the sets
$A\cap N_R(x)$, $x\in S$, and $A\cap N_H(u)$, $u\in J_0$.
Each such set changes by a symmetric difference of size at most
$u_{\rm ch}$. Lemma~\ref{lem:pr:rt1-stability} therefore bounds the change in
each of these counts by $(|S|+|J_0|)u_{\rm ch}\le(r+6)u_{\rm ch}$.
For the hub counts $|B\cap N_H(S)|$, the same argument applied to the sets
$B\cap N_H(x)$, $x\in S$, gives $|S|u_{\rm ch}\le(r+6)u_{\rm ch}$.
Since $P_{\rm el},q,s$ are fixed, the two evaluations use the same neighborhood
targets. The normalized changes are at most $(r+6)u_{\rm ch}/a$ and
$(r+6)u_{\rm ch}/|B|\le2(r+6)u_{\rm ch}/(\kappa a)$, respectively.

\paragraph{Degrees and restricted balances.}

For $A_0\subseteq V$, $B_0\subseteq U$, $v\in V$, $u\in U$,
each of
\begin{equation*}
 |d_{\widetilde R}(v;A_0)-d_R(v;A_0)|,\quad
 |d_{\widetilde H}(v;B_0)-d_H(v;B_0)|,\quad
 |d_{\widetilde H}(u;A_0)-d_H(u;A_0)|
\end{equation*}
is at most $u_{\rm ch}$.
The restricted balance
$b_{\mathcal Q}^{A_0,B_0}(v)=d_R(v;A_0)-2d_H(v;B_0)$
therefore satisfies
\begin{equation*}
 \bigl|b_{\widetilde{\mathcal Q}}^{A_0,B_0}(v)
       -b_{\mathcal Q}^{A_0,B_0}(v)\bigr|\le3u_{\rm ch}.
\end{equation*}

\paragraph{Large cuts.}
Let $G_{\rm cut}:=H[A,B]$ and $\widetilde G_{\rm cut}:=\widetilde H[A,B]$, or let
$G_{\rm cut},\widetilde G_{\rm cut}$
be the bipartite representations of $R[A],\widetilde R[A]$, respectively,
with the directions inherited from $R\cup\widetilde R$.
In either case the two graphs have the same parts, which we denote by $A_1,A_2$.
The parts are $(A,B)$ or $(A_{\rm out},A_{\rm in})$, so
$\min\{|A_1|,|A_2|\}\ge\kappa a/2$.
The graph with edge set $F_{\rm cut}:=E(G_{\rm cut})\setminus E(\widetilde G_{\rm cut})$ has
maximum degree at most $u_{\rm ch}$, and $G_{\rm cut}-F_{\rm cut}\subseteq\widetilde G_{\rm cut}$.
Let $0\le\delta<1/4$ and $h>0$, and suppose that $G_{\rm cut}$ satisfies the $(\delta,h)$
large-cut condition and $h':=h-u_{\rm ch}/\min\{|A_1|,|A_2|\}>0$.
Lemma~\ref{lem:pr:cut-stability}, with $G_{\rm cut}$, $F_{\rm cut}$ and $u_{\rm ch}$ playing
the roles of $J$, $F$ and $b$, shows that $G_{\rm cut}-F_{\rm cut}$, and hence
$\widetilde G_{\rm cut}$,
satisfies the $(\delta,h')$ large-cut condition.
Thus the cut coefficient decreases by at most $2u_{\rm ch}/(\kappa a)$ whenever
$h'>0$, with the same $\delta$ and the same parts.

Let $C_{\rm loc}$ be the constant $C_{\rm stab}$ of
Lemma~\ref{lem:completion:ordinary-estimate-changes} for $r$, with $B_{\rm loc}$ playing the
role of $B_\omega$. Let $C_\triangle$ be the constant $C_{\rm stab}$ of
Lemma~\ref{lem:completion:triangle-load-changes} with $B_\triangle$ playing the role of
$B_\omega$. Let $C_{\rm pack}$ be the constant $C_{\rm stab}$ of
Lemma~\ref{lem:completion:ordinary-wheel-changes} for $r$, $k$ and $B_\omega$.
A common choice for all the bounds in
\eqref{eq:completion:ordinary-comparison-summary} is
\begin{equation}
 C_{\rm ch}:=C_{\rm ch}^{\rm ord}(r,k,\kappa,q_*,B_{\lambda},B_{\omega})
 :=\max\{2(r+6)/\kappa,C_{\rm loc},C_\triangle,C_{\rm pack}\}.
\label{eq:completion:ordinary-change-constant}
\end{equation}
Here $C_{\rm loc}$, $C_\triangle$ and $C_{\rm pack}$ bound the changes of the weighted
sums, and $2(r+6)/\kappa$ covers the remaining bounds derived above.

\subsection{The packing}
\label{subsec:completion:ordinary-packing}
\begin{proof}[Proof of Lemma~\ref{lem:completion:ordinary-cover-down}]
\startlocalclaims
Fix the orientation of Lemma~\ref{lem:completion:ordinary-near:balance} and the weightings of
Lemmas~\ref{lem:completion:ordinary-near:local}
and~\ref{lem:completion:ordinary-near:packing}. With probability at least $1-N^{-1/2}$,
the conclusions of Lemmas~\ref{lem:completion:ordinary-near:balance}--\ref{lem:completion:ordinary-near:packing} hold. Fix such an outcome, and let $\mathcal R$ be
as in the lemma.
Claim~\ref{clm:protected:inner:ordinary} uses the balances at the vertices of $I$ and
the cuts on $(I,J)$, Claim~\ref{clm:protected:deep:ordinary} uses
Lemmas~\ref{lem:completion:ordinary-near:nbhd} and~\ref{lem:completion:ordinary-near:local} on $(V,U;V,U)$, and Claim~\ref{clm:protected:active:ordinary} uses
Lemma~\ref{lem:completion:ordinary-near:packing}, the balances, the cuts on $(V',U')$ and
Lemmas~\ref{lem:completion:ordinary-near:nbhd} and~\ref{lem:completion:ordinary-near:local} on $(I',J';V',U')$.

Since $\omega_{\rm est}\le\varrho_*/8$,
$10\alpha\le\alpha_0/2$ and $\delta\le\varepsilon_*/4$, the bounds
\eqref{eq:protected:geometry:ordinary} give $\omega_{\rm est}N\le M\le N$ and
$\omega_{\rm est}m\le|J|\le m$, and the estimates
\eqref{eq:family:protected-profiles:ordinary} hold with $\varepsilon_*N/4$,
$\varepsilon_*m/4$ and $\delta_{C_r}+10\alpha$ in place of $\delta N$, $\delta m$ and
$\delta_{C_r}+\alpha_0/2$.
We use \eqref{eq:protected:geometry:ordinary} and
\eqref{eq:family:protected-profiles:ordinary} in this form. The following constants
depend only on $r,k,\alpha,\omega_{\rm est},\varrho_*$ and $s_*$.
Let $\varepsilon_{\rm ep}:=s_*/64$, the constant $\varepsilon$ of
Lemma~\ref{lem:pr:ordinary-endpoints} for $s_*/4$ playing the role of $\lambda$, and let
$c_{\rm nb}:=s_*\omega_{\rm est}/4$.
Let $\beta_*$ be given by Lemma~\ref{lem:completion:local-extensions} with
$\omega_{\rm est}$ playing the role of $\varrho_*$ and with the same $s_*$, and set
$\beta_0:=\min\{\omega_{\rm est}\beta_*,s_*^2\omega_{\rm est}/8\}$.
Let $K_{\rm fac},E_{\rm fac}$ be the constants $C_{\rm err},\eta_{\rm fac}$ of
Lemma~\ref{lem:completion:ordinary-local-factor}, and, when $r=3$, let
$K_\triangle,E_\triangle$ be the constants $C,\eta_{\rm fac}$ of
Lemma~\ref{lem:completion:triangle-endpoint-factor}, both with $\varrho_*s_*$
and $\omega_{\rm est}^{-1}$ playing the roles of $p_*$ and $B_\lambda$, and with
$\omega_{\rm est}/2$ playing the role of $\kappa$ in the second.
Let $C_{\rm ch}$ be the constant of
Section~\ref{subsec:completion:ordinary-comparisons}, given in \eqref{eq:completion:ordinary-change-constant}, with $\omega_{\rm est}$,
$\varrho_*s_*$ and $\omega_{\rm est}^{-1}$ playing the roles of $\kappa$, $q_*$
and both $B_\lambda$ and $B_\omega$. Its size, density and coefficient bounds hold for the local tuple
$(V,U;V,U)$ in Claim~\ref{clm:protected:deep:ordinary} and for the packing pair
$(V',U')$ and the local tuple $(I',J';V',U')$ in
Claim~\ref{clm:protected:active:ordinary}, by \eqref{eq:protected:geometry:ordinary},
\eqref{eq:family:protected-profiles:ordinary}, Lemma~\ref{lem:completion:ordinary-near:local},
\eqref{eq:completion:ordinary-weight-bounds} and the size bounds at the start of the
proof of Claim~\ref{clm:protected:active:ordinary}.
Let $\varepsilon_{\rm pk}$ be the constant called $\varepsilon_*$ in
Lemma~\ref{lem:new:relative-ordinary-packing} with $\omega_{\rm est}/2$ playing the role of
$\omega$, $\omega_{\rm est}$ playing the roles of $\beta,\delta_{\rm cut},h_{\rm cut}$ and
$\omega_{\rm est}^{-1}$ playing the role of $B_\omega$, and set
$\varepsilon_0:=\varepsilon_{\rm pk}/2$.
When $r\ge4$, let $\eta_{\rm end}$ and $\zeta_{\rm end}$ be the constants $\eta_0$ and
$\zeta$ of Theorem~\ref{thm:new:fresh-candidacy} with $s_*/2$, $c_{\rm nb}$ and
$\varepsilon_{\rm ep}/2$ playing the roles of $p_*$, $a$ and $\epsilon$.
The proof of Claim~\ref{clm:protected:deep:ordinary} defines constants $C_0,C_E,C_D$,
and Step~1 of the proof of Claim~\ref{clm:protected:active:ordinary} names constants
$\eta_{\rm fr},\zeta_{\rm fac}$. These five constants also depend only on these parameters.
We choose new constants $\xi$, $\eta$, $\zeta_*$, $t_0$, $\varepsilon_1$ and
$C_{\rm cov}$ such that
\begin{equation*}
\delta_{\rm bal}\ll\xi\ll\sigma\ll\eta_{\rm bal}\ll\eta\ll\gamma\ll\epsilon
\ll\varepsilon_*\ll\zeta_*\ll t_0\ll\varepsilon_1,1/C_{\rm cov}
\ll\alpha,\varrho_*,s_*,\omega_{\rm est},1/k,1/r,
\end{equation*}
as \eqref{eq:completion:ordinary-near-hierarchy} allows, and as $1/N\ll1/d,\delta$ we
may take $N$ sufficiently large in terms of $d$ and these constants.

Claim~\ref{clm:protected:inner:ordinary} chooses a sparse subgraph $D$ of
$\mathcal R[I\cup J]$ with $D[T\cup W]=\varnothing$ such that
$\mathcal R[I\cup J]-D$ is $r$-wheel-divisible. The edges of
$\mathcal R[I\cup J]-D$ at $T\cup W$ remain, so the other edges of $\mathcal R$
at $T\cup W$ have the degrees of a divisible graph there.
Claim~\ref{clm:protected:deep:ordinary} first extends each edge of $D$
incident with $T\cup W$ to a wheel whose other vertices lie outside $I\cup J$.
It covers the remaining edges from $T\cup W$ to the outside of $I\cup J$
by wheels with just one vertex in $I\cup J$. Thus the edges that these two packings use inside $I\cup J$ are precisely the edges of $D$ incident
with $T\cup W$, and they have maximum degree at most $\sigma|I|$.
Claim~\ref{clm:protected:active:ordinary} covers the remaining edges with an
endpoint outside $I\cup J$, following \cite[Lemma~2.7.1]{Oviedo2024Thesis}, and
Claim~\ref{clm:protected:restore:ordinary} checks the conclusions.

The proof of Claim~\ref{clm:protected:active:ordinary} uses four further
parameters, each defined where it first appears. The reservoirs of its Step~1
retain each edge of $\mathcal Q'$ with exactly one endpoint in $I'\cup J'$
independently with probability $\tau=\gamma^4$, where $\mathcal Q'$ is the graph
defined before the claim. In Step~2, the approximate packing is found in the graph
$\mathcal Q^-$ defined there, which contains neither the reservoirs nor the edges inside $I'\cup J'$. It leaves uncovered a subgraph of $\mathcal Q^-$ with $\Delta_*$ at most $\gamma_0n'$, where
$\gamma_0=\gamma^{36}$, and the wheels that cover the edges of this subgraph with
both endpoints outside $I\cup J$ have a union with $\Delta_*$ at most
$\gamma_{\rm cov}n'$, where $\gamma_{\rm cov}=\gamma^{12}$. The packing of the
claim uses a graph with $\Delta_*$ at most $\nu N$ inside $I'\cup J'$, where
$\nu=\gamma\epsilon/200$. Together with the bound $C_{\rm cov}\xi m$ on
$\Delta_*(D)$ from Claim~\ref{clm:protected:inner:ordinary}, this gives the
bound $\gamma m$ in \eqref{eq:family:protected-output:ordinary}.

Let $\mathfrak C:=\mathcal R[I\cup J]$.
\begin{localclaim}\label{clm:protected:inner:ordinary}
There is an extended subgraph
$D\subseteq\mathfrak C$ with $D[T\cup W]=\varnothing$ and
$\Delta_*(D)\le C_{\rm cov}\xi m$ such that $\mathfrak C-D$ is $r$-wheel-divisible.
\end{localclaim}
\begin{proof}
Let $F_R:=R_{\mathcal R}[T]$ and $F_H:=H_{\mathcal R}[T,W]$,
regarded as subgraphs on $I$ and $(I,J)$, respectively.
We apply Lemma~\ref{lem:new:relative-ordinary-correction} to the rim
and spoke graphs of $\mathfrak C$, with forbidden subgraphs $F_R,F_H$,
with $m,I,J$ and $\delta_{\rm bal}$ playing the roles of $n,V,U$ and $\eta$, with
$\omega_{\rm est}$ playing the roles of $\omega$, $h$ and $\delta_0$, and with the same $r,\xi$.
The ratio $\omega_{\rm est}m\le|J|\le m$ follows from
\eqref{eq:protected:geometry:ordinary} and $\omega_{\rm est}\le\varrho_*/8$.
The spoke graph $H_{\mathcal R}[I,J]$ and the bipartite representation
$R^\to[I]$ of the oriented rim graph have cut parameters
$(\omega_{\rm est},2\omega_{\rm est})$ by
\eqref{eq:protected:ordinary-cut-data}.
After excluding $F_H,F_R$, these graphs become
$H_{\mathcal R}[I,J]-H_{\mathcal R}[T,W]$ and
$R^\to[I]-R^\to[T]$, on their original parts.
In each case the deleted graph has maximum degree at most
$|T|+|W|\le2\epsilon m$, and the smaller part has size at least
$\omega_{\rm est}m$. Lemma~\ref{lem:pr:cut-stability}, with $\omega_{\rm est}$,
$2\omega_{\rm est}$ and $2\epsilon m$ playing the roles of $\delta$, $h$ and $b$,
therefore gives a remaining cut coefficient at least
$2\omega_{\rm est}-\frac{2\epsilon}{\omega_{\rm est}} \ge\omega_{\rm est}$.
For every $v\in I$, \eqref{eq:protected:ordinary-reference-errors}
gives $|b_{\mathcal R}^{I,J}(v)|\le\delta_{\rm bal}m$.
Lemma~\ref{lem:new:relative-ordinary-correction} gives $D$ with
$\Delta_*(D)\le10\xi m\le C_{\rm cov}\xi m$.
\end{proof}
Fix $D$ from Claim~\ref{clm:protected:inner:ordinary}.
Define $\mathcal K$ and the set $E_{\rm del}$ by
\begin{equation*}
 E(\mathcal K):=\operatorname{star}(E(\mathfrak C-D);T\cup W),\qquad
 E_{\rm del}:=\operatorname{star}(E(D);T\cup W),
\end{equation*}
and let $\mathcal Q:=\mathcal R-\mathcal K$.
Since $\mathcal K$ contains every edge of $\mathfrak C-D$
incident with $T\cup W$, its degrees at these vertices satisfy
\begin{equation*}
 d_{R_{\mathcal K}}(v)=d_{R_{\mathfrak C-D}}(v),\quad
 d_{H_{\mathcal K}}(v)=d_{H_{\mathfrak C-D}}(v)\quad(v\in T),\qquad
 d_{H_{\mathcal K}}(u)=d_{H_{\mathfrak C-D}}(u)\quad(u\in W).
\end{equation*}
Here, $R_{\mathcal K},H_{\mathcal K}$ are the rim and spoke graphs
of $\mathcal K$, and $R_{\mathfrak C-D},H_{\mathfrak C-D}$ are those of $\mathfrak C-D$.
Moreover,
$\operatorname{star}(E(\mathcal Q[I\cup J]);T\cup W)=E_{\rm del}$
and $\Delta_*(E_{\rm del})\le C_{\rm cov}\xi m\le\xi N$. The identity follows from
$\mathcal R[I\cup J]=\mathfrak C$, and the bound from
$\Delta_*(D)\le C_{\rm cov}\xi m$, $m\le\epsilon N$ and $C_{\rm cov}\epsilon\le1$.

\Needspace{5\baselineskip}
Let $X:=V\setminus I$ and $Z:=U\setminus J$. In the rest of this proof, $X$
denotes this set and not the set of vertex roots of a local tuple, and every
local tuple is written out explicitly.
Among the edges of $\mathfrak C$ incident with $T\cup W$, those in
$E_{\rm del}$ will be covered and those in $\mathcal K$ will remain.
The subsequent packings lie in $\mathcal Q=\mathcal R-\mathcal K$,
and the final remainder is obtained from $\mathcal R$ by removing
only their wheels.
\begin{localclaim}\label{clm:protected:deep:ordinary}
There are edge-disjoint ordinary $r$-wheel packings $\mathcal P_E,\mathcal P_D$
in $\mathcal Q$ such that, writing
$F_E:=\bigcup_{W(C,u)\in\mathcal P_E}W(C,u)$ and
$F_D:=\bigcup_{W(C,u)\in\mathcal P_D}W(C,u)$, we have
\begin{equation*}
 E(F_E)\cap E(\mathcal Q[I\cup J])=E_{\rm del},\qquad
 |E(W(C,u))\cap E_{\rm del}|=1\quad(W(C,u)\in\mathcal P_E),\qquad
 \Delta_*(F_E)\le C_E\sqrt\xi N.
\end{equation*}
We write $\mathcal Q_0:=\mathcal Q-F_E$. Then
\begin{equation}
\begin{gathered}
 \operatorname{star}(E(\mathcal Q_0);T\cup W)\subseteq E(F_D),\quad
 \operatorname{star}(E(F_D);(I\setminus T)\cup(J\setminus W))=\varnothing,\\
 \max_{z\in X\cup Z}|\{e\in E(F_D):z\in e\}|\le C_D(|T|+|W|).
\end{gathered}
\label{eq:completion:deep-output:ordinary}
\end{equation}
Every wheel of $\mathcal P_D$ has exactly one vertex in $T\cup W$, and its
other vertices lie in $X\cup Z$.
\end{localclaim}
\begin{proof}
We apply Lemma~\ref{lem:completion:local-extensions}, with the parameters fixed for
$\beta_*$, on $(V,U)$ using Lemma~\ref{lem:completion:ordinary-near:nbhd}. Since
$|U|\ge\omega_{\rm est}N$ and $\beta_0\le\omega_{\rm est}\beta_*$, the
rim-neighbor intersections in \ref{item:extensions:ordinary-vertex} and the
common-hub sets in \ref{item:extensions:ordinary-index} have size at least $\beta_0N$.
Set $C_0:=20r/\beta_0$, $C_E:=3r$ and $C_D:=r+3(C_0+1)$.

\paragraph{Covering the edges of $E_{\rm del}$.}
We extend the edges of $E_{\rm del}$ successively to edge-disjoint ordinary
$r$-wheels. For a rim edge $xy$, the hub is chosen in
$(U\setminus J)\cap N_{H_{\mathcal R}}(x)\cap N_{H_{\mathcal R}}(y)$.
The endpoints have $\pi$-distance greater than $3d$, so
Lemma~\ref{lem:completion:local-extensions}\textup{\ref{item:extensions:ordinary-index}}
gives at least $\beta_0N$ choices before exclusions.
The remaining rim is an $x$--$y$ path of length $r-1$, with internal
vertices in $V\setminus I$ adjacent to the chosen hub.
For a spoke $xu$, the hub is $u$ and all other rim vertices lie
in $V\setminus I$. Successive rim vertices are chosen using
\ref{item:extensions:ordinary-vertex}, with two rim adjacencies
at the final choice. For $r=3$, a prescribed rim edge requires one
common rim neighbor of its endpoints, whereas a prescribed spoke
requires two new rim vertices, the second adjacent to the first and to $x$.

Let $f_E(v)$ count the previous free choices of $v\in V\setminus I$
as a rim vertex, and let $g_E(u)$ count the wheels for which
$u\in U\setminus J$ was freely chosen as hub. We may choose $v$ freely as a rim vertex
only while $f_E(v)<\sqrt\xi N$, and $u$ freely as a hub only while $g_E(u)<\sqrt\xi N$.
There are at most $\xi N^2$ prescribed edges and at most $r+1$ free
choices per wheel, so at most $(r+1)\sqrt\xi N$ vertices and hubs
have reached the limit. At any vertex, the wheels for prescribed
edges incident with it contribute degree at most $r\xi N$,
and its free choices contribute at most $r\lceil\sqrt\xi N\rceil$.
Since $\xi\le1$ and $\sqrt\xi N\ge1$, each partial union has maximum degree
at most $C_E\sqrt\xi N$.
Consequently previously used edges exclude at most $C_{\rm cov}\sqrt\xi N$
candidates at each extension or hub choice, and so do the vertices and hubs at
the limit. Each new rim vertex avoids $I$ and the vertices at $\pi$-distance
at most $3d$ from a rim vertex already in the current wheel, and each new hub
avoids $J$. So at most $2\epsilon N+2C_{\rm cov}\sqrt\xi N+O_r(d)<\beta_0N/2$
candidates are excluded.
Every wheel meets $\mathcal Q[I\cup J]$ exactly in its prescribed edge,
so no later edge of $E_{\rm del}$ is used.
Let $\mathcal P_E$ be this packing and $F_E$ its union.
If $E_{\rm del}=\varnothing$, both are empty.

\paragraph{Covering the edges incident with $T\cup W$.}

Recall that $\mathcal Q_0=\mathcal R-\mathcal K-F_E$, and let
$h:=|T|+|W|\le2\epsilon m\le2\epsilon^2N$. Also $|I|+|J|\le2\epsilon N$.
Since $\operatorname{star}(E(\mathcal Q[I\cup J]);T\cup W)=E_{\rm del}$ and
$E(F_E)\cap E(\mathcal Q[I\cup J])=E_{\rm del}$, all edges of
$\mathcal Q_0$ at $T\cup W$ go to $X\cup Z$.
Writing $R_0,H_0$ for the rim and spoke graphs of $\mathcal Q_0$, we have
$d_{R_0}(v)=2d_{H_0}(v)$ for $v\in T$ and
$r\mid d_{H_0}(u)$ for $u\in W$.
Indeed, $\mathcal R$ is divisible, $\mathcal K$ has the same degrees
as the divisible graph $\mathfrak C-D$ at these vertices, and $F_E$
is a union of wheels.

Let $f_D(v)$ count previous choices of $v\in X$ as an internal
vertex of a path constructed below. A new internal vertex is chosen
only while $f_D(v)<C_0h$.
We construct the packing successively, maintaining
\begin{equation}
 \max_{z\in X\cup Z}|\{e\in E(F_{\rm old}):z\in e\}|\le C_Dh,
 \label{eq:cleanup:partial-degree:ordinary}
\end{equation}
where $F_{\rm old}$ is the union of the wheels chosen so far for $\mathcal P_D$.
The bound \eqref{eq:cleanup:partial-degree:ordinary} holds for the
empty packing. Suppose it holds for the union $F_{\rm old}$ of the
wheels already chosen. The unused graph is $\mathcal Q_0-F_{\rm old}$.
At the start of each new root, we evaluate the local estimates in
$\mathcal Q_0-(F_{\rm old}[X\cup Z])$, which removes only the edges
of $F_{\rm old}$ induced on $X\cup Z$.
Its additional edges, compared with $\mathcal Q_0-F_{\rm old}$,
are incident with previously processed roots in $T\cup W$.
Each wheel constructed below uses only its current root and vertices
of $X\cup Z$, so it uses none of these additional edges.
The bound for the current partial packing gives
$\Delta_*(F_{\rm old}[X\cup Z])\le C_Dh$, and $\Delta_*(\mathcal K)\le|I|+|J|\le2\epsilon N$. Hence
\begingroup\displaywidowpenalty=10000
\begin{equation*}
 \Delta_*\bigl((\mathcal Q_0-(F_{\rm old}[X\cup Z]))
                 \triangle\mathcal R\bigr)
 \le C_{\rm cov}\epsilon N+C_E\sqrt\xi\,N+C_Dh.
\end{equation*}\endgroup
With the coefficients on $(V,U)$ fixed as in
Lemma~\ref{lem:completion:ordinary-near:local}, Section~\ref{subsec:completion:ordinary-comparisons}
bounds the changes in $Z^V_{v,\{u\}}$ and, when $r=3$, in $Z_{x,v},Z_{x,u}$
by $C_{\rm ch}C_{\rm cov}(\epsilon+\sqrt\xi+h/N)$ when we pass from $\mathcal R$ to
$\mathcal Q_0-(F_{\rm old}[X\cup Z])$, as $C_{\rm cov}\ge C_E,C_D$. The same bound
controls the change in each neighborhood count after division by $N$ for counts
of rim vertices and by $|U|$ for counts of hubs.

We check the hypotheses of Lemma~\ref{lem:completion:ordinary-local-factor}
at each hub and, when $r=3$, those of
Lemma~\ref{lem:completion:triangle-endpoint-factor} at each root, both on the
whole sets $(V,U)$. Write $R_{\rm loc},H_{\rm loc}$ for the rim and spoke graphs
of $\mathcal Q_0-(F_{\rm old}[X\cup Z])$ and set $D_V:=2|U|/\varrho$. By
\eqref{eq:family:protected-profiles:ordinary} and $\delta_{C_r}\ge1/2$
(Proposition~\ref{prop:four:lower}), $D_V=d_P(v)\pm\varepsilon_*N/4\in[N/2,2N]$
for $v\in V$.
For a hub $u$, the family $\mathcal C_{\{u\}}$ consists of the
$r$-cycles in $R_{\rm loc}[N_{H_{\rm loc}}(u)]$ whose vertex sets
are $(3d,\pi)$-separated, with weights
$\phi_{\{u\}}(C):=2\lambda_V(C)/(D_Vq^rs^{r-1})$.
When $r=3$, the family $\mathcal T_x$ consists of triangles
$\{u,v,w\}$ with $u\in N_{H_{\rm loc}}(x)$,
$v,w\in N_{R_{\rm loc}}(x)$, $vw\in E(R_{\rm loc})$,
$vu,wu\in E(H_{\rm loc})$ and $\operatorname{dist}_\pi(v,w)>3d$.
Their weights are $\phi_x(u,v,w):=\lambda_{V,x}(vw)/(|U|q^2s^3)$.
Adjoining $xv,xw,xu$ to such a triangle gives an ordinary
$3$-wheel with hub $u$.
Let
$\delta_P(V):=N^{-1}\max_{v\in V}|d_P(v)-2|U|/\varrho|$.
For the graph $\mathcal Q_0-(F_{\rm old}[X\cup Z])$, let $e_{\rm rt}$
be the larger of the two maximum errors in
\eqref{eq:completion:ordinary-neighbourhoods}, normalized by $N$ and $|U|$,
respectively,
let $e_Z:=\max_{v\in V,u\in U}|Z^V_{v,\{u\}}-\ell^V_v|$,
and, when $r=3$, let $e_\triangle$ be the maximum of
$|Z_{x,v}-m_{x,v}|$ and $|Z_{x,u}-m_{x,u}|$ over the roots specified in
\eqref{eq:protected:ordinary-triangle-loads} for the domain $(V,U;V,U)$.
Here $\delta_P(V)\le\varepsilon_*/4$ by
\eqref{eq:family:protected-profiles:ordinary}, $\Delta(F_{\pi,\le3d})\le6d$, and each of $e_{\rm rt}$, $e_Z$ and, when $r=3$, $e_\triangle$
is at most $\varepsilon_*+C_{\rm ch}C_{\rm cov}(\epsilon+\sqrt\xi+2\epsilon^2)$ by
Lemmas~\ref{lem:completion:ordinary-near:nbhd} and~\ref{lem:completion:ordinary-near:local} and the change estimate. So
\begin{equation*}
\begin{gathered}
 K_{\rm fac}\bigl(\delta_P(V)+6d/N\bigr)+e_Z\le E_{\rm fac}/2,\\
 2\delta_P(V)/\omega_{\rm est}+6K_\triangle d/N+e_\triangle
       \le E_\triangle/2\qquad(r=3).
\end{gathered}
\end{equation*}
For $r=3$ we also have
$\frac{q\,d_P(x)}{2|U|s}=1\pm \frac{2\delta_P(V)}{\omega_{\rm est}}$ for all
$x\in V$, and $\delta(P)\ge(3/4+\alpha)N$ by
\eqref{eq:family:protected-profiles:ordinary} and $\delta_{C_3}\ge3/4$. The
neighborhood hypotheses of both lemmas concern at most three rim vertices, at most
two when $r\ge4$, and at most two hubs, so they follow from \eqref{eq:completion:ordinary-neighbourhoods},
as $e_{\rm rt}$ is below the error thresholds of both lemmas. As $N$ is large, $\Delta(F_{\pi,\le3d})/N\le6d/N$ is below the threshold for
$\Delta(F)/a$ in Lemma~\ref{lem:completion:ordinary-local-factor} and, when $r=3$, the
threshold $\tau_0$ of Lemma~\ref{lem:completion:triangle-endpoint-factor}.
We first cover the spokes at the hubs in $W$, one hub at a time.
At the step for $u$, let
$\mathcal Q_u:=\mathcal Q_0-(F_{\rm old}[X\cup Z])$, and let $R_u,H_u$
be its rim and spoke graphs. The wheels chosen at earlier roots for $\mathcal P_D$
avoid $u$,
so $N_{H_u}(u)=N_{H_0}(u)\subseteq X$ and
$r\mid d_{H_u}(u)$.
We apply Lemma~\ref{lem:completion:ordinary-local-factor} with $V$, $\{u\}$, $R_u$ and
$H_u[V,\{u\}]$ playing the roles of $A$, $J$, $R$ and $H$.
The resulting $C_r$-factor on $N_{H_u}(u)$ has maximum degree two.
Adjoining its spokes at $u$ gives ordinary $r$-wheels and degree
at most three at each vertex of $X$.
Thus these wheels contribute at most $3|W|$ to the degree at any vertex of $X$.

We next cover the rim edges and spokes at the vertices of $T$.
At the step for $x$, let
$\mathcal Q_x:=\mathcal Q_0-(F_{\rm old}[X\cup Z])$, with rim and spoke
graphs $R_x,H_x$, and let
$S_x:=N_{R_x}(x;V)$, $T_x:=N_{H_x}(x;U)$ and $m_x^{\rm ep}:=|T_x|$.
The wheels chosen at earlier roots for $\mathcal P_D$ avoid $x$, so these are its
unused
neighbor sets and $|S_x|=2|T_x|$.
For $r\ge4$, let $P_x^{\rm el}:=N_{P_{\rm el}}(x;V)$.
The five endpoint estimates \eqref{eq:local:ordinary-candidacy}
follow here from \eqref{eq:completion:ordinary-neighbourhoods}
with error $e_{\rm rt}$:
taking $S=\{x\}$ in the rim-vertex count gives estimates for $|S_x|$ when $J_0=\varnothing$ and for $|N_{H_x}(u)\cap S_x|$ when $J_0=\{u\}$. Counting hubs adjacent to all vertices of $\{x\}$, $\{x,v\}$ or $\{x,v,v'\}$
gives $|T_x|$, $|N_{H_x}(v)\cap T_x|$ and
$|N_{H_x}(v)\cap N_{H_x}(v')\cap T_x|$.
Here, $v,v'\in P_x^{\rm el}$. The last bound is required only when
$vv'\notin E(F_{\pi,\le3d})$, so each of the root sets in these hub counts is independent in $F_{\pi,\le3d}$. The bound with $J_0=\{u\}$
holds for every $u\in U$, whether or not $xu\in E(H_x)$.
Using the estimates for $|T_x|$ and $|S_x|$ to normalize the degrees
into the respective parts of $D_x:=H_x[S_x,T_x]$, we obtain
$d_{D_x}(v)=(s\pm C_{\rm ep}e_{\rm rt})|T_x|$ for $v\in S_x$
and $d_{D_x}(u)=(s\pm C_{\rm ep}e_{\rm rt})|S_x|$ for $u\in T_x$, with
$C_{\rm ep}:=4/(s_*\omega_{\rm est})$, as $e_{\rm rt}\le s_*/2$.
For distinct $v,v'\in S_x$ with $vv'\notin E(F_{\pi,\le3d})$,
their common neighborhood in $T_x$ has size at most
$(s^2+C_{\rm ep}e_{\rm rt})m_x^{\rm ep}$.
Each $v\in S_x$ has at most $6d$ neighbors in $F_{\pi,\le3d}$.
Lemma~\ref{lem:new:cuts-from-codegrees} therefore gives
$e_{D_x}(S_1,T_1)\ge(s/2)|S_1||T_1|$ whenever
$S_1\subseteq S_x$, $T_1\subseteq T_x$ and
$|S_1|,|T_1|\ge\varepsilon_{\rm ep}m_x^{\rm ep}$.
Indeed, Lemma~\ref{lem:new:cuts-from-codegrees} bounds
$\left|e_{D_x}(S_1,T_1)/(|S_1||T_1|)-s\right|$ by
$\sqrt{3C_{\rm ep}e_{\rm rt}/\varepsilon_{\rm ep}
+(6d+1)/(\varepsilon_{\rm ep}^2m_x^{\rm ep})}\le s/2$
since $e_{\rm rt}$ is small, $N$ is large and $m_x^{\rm ep}\ge s\omega_{\rm est}N/2$.
We apply Lemma~\ref{lem:pr:ordinary-endpoints} to $D_x$, with $S_x$, $T_x$,
$m_x^{\rm ep}$, $s_*/4$, $F_{\pi,\le3d}[S_x]$ and $6d$ playing the roles of $S$, $T$,
$m$, $\lambda$, $B_0$ and $b_0$. Its degree hypotheses hold as $C_{\rm ep}e_{\rm rt}\le s/2$, and it gives a partition
$S_x=\dot\bigcup_{u\in T_x}\{v_u,w_u\}$ with
$v_uu,w_uu\in E(H_x)$ and $\operatorname{dist}_\pi(v_u,w_u)>3d$.
All these endpoint spokes are reserved before any internal path
vertex is chosen. For each $u\in T_x$, choose a path of length $r-2$ from $v_u$ to
$w_u$ in $R_x[X\cap N_{H_x}(u)]$, avoiding previously used rim edges.
Choose its internal vertices so that their spokes to $u$ are unused
and unreserved. The path, the spokes from its vertices to $u$ (including the two
reserved endpoint spokes), and $xv_u,xw_u,xu$ form an ordinary $r$-wheel.

For $r=3$, Lemma~\ref{lem:completion:triangle-endpoint-factor},
applied to $\mathcal Q_x$ on $(V,U)$ with root $x$,
gives a factor from $\mathcal T_x$ on $S_x\mathbin{\dot\cup} T_x$.
For each triangle on $\{v,w,u\}$, with $v,w\in S_x$ and $u\in T_x$,
adjoining $xv,xw,xu$ gives an ordinary $3$-wheel.
The wheels for this root have degree at most three at every vertex of $X\cup Z$.

There are at most $N$ pairs per root $x\in T$ and at most $r$
internal choices per pair, so $\sum_{v\in X}f_D(v)\le rNh$.
For $h\ge1$, at most $rN/C_0=\beta_0N/20$ vertices have reached
the limit $C_0h$.
For each root $x\in T$, every vertex of $S_x$ lies in one assigned
pair and every hub in $T_x$ is assigned one pair.
These prescribed incidences contribute degree at most $r$ per root
at every vertex of $X\cup Z$, and each use as an internal vertex contributes
at most three.
For $h\ge1$, the left side of \eqref{eq:cleanup:partial-degree:ordinary} is
therefore at most $3|W|+r|T|+3\lceil C_0h\rceil\le C_Dh$. Of the at least
$\beta_0N$ candidates for a path vertex from
Lemma~\ref{lem:completion:local-extensions}\textup{\ref{item:extensions:ordinary-vertex}},
at most $\epsilon N+\beta_0N/20$ lie in $I$ or have reached the usage limit.
The new vertex must supply at most two rim edges and its spoke to the hub.
Requiring these edges to be unused and unreserved excludes at most
$3C_E\sqrt\xi\,N+O_r(C_Dh)$ further candidates, and separation from
the other rim vertices of the current wheel excludes $O_r(d)$ more.
Since $h\le2\epsilon^2N$, this leaves a choice at each step. This proves~\eqref{eq:cleanup:partial-degree:ordinary}
throughout the construction.

Every wheel of $\mathcal P_D$ meets $T\cup W$ only at its root.
Processing all roots therefore covers
$\operatorname{star}(E(\mathcal Q_0);T\cup W)$.
If $h=0$, the packing is empty.
\end{proof}

Fix the packings in Claim~\ref{clm:protected:deep:ordinary} and let
$\mathcal Q':=(\mathcal Q-F_E-F_D)[V'\cup U']$. Set $\nu:=\gamma\epsilon/200$.

\begin{localclaim}\label{clm:protected:active:ordinary}
There is an ordinary $r$-wheel packing in $\mathcal Q'$ with union $F_U$ such that
\begin{equation}
 E(\mathcal Q')\setminus E(\mathcal Q'[I'\cup J'])\subseteq E(F_U),
 \qquad \Delta_*(F_U[I'\cup J'])\le\nu N.
 \label{eq:completion:active-output:ordinary}
\end{equation}
\end{localclaim}
\begin{proof}
The proof has four steps. Step~1 reserves boundary edges, and Step~2 finds an
approximate wheel packing and covers every remaining edge with both endpoints in
$X\cup Z$. Step~3 chooses factors and, for $r\ge4$, endpoint assignments, all
with pairwise disjoint edge sets. For $r\ge4$, Step~4 joins each
assigned pair by a path inside $I'$. Step~2 gives the hub congruences and
rim--spoke degree identities needed in Step~3. We first verify the estimates for $\mathcal Q'$.

\paragraph{Bounds on the graph $\mathcal Q'$.}
Throughout the proof of this claim, let
\begin{equation*}
 V_0:=V',\quad U_0:=U',\quad A:=I',\quad B:=J',\quad
 n:=|V_0|,\quad a:=|A|,\quad P_0:=P[V_0].
\end{equation*}
Thus $n=n'=N-|T|$ and $a=m-|T|$. Set $h:=|T|+|W|$.
Let $G,H$ be the rim and spoke graphs of $\mathcal Q'$.
We orient $G$ by restricting the fixed orientation of
$P_{\rm el}$ in Lemma~\ref{lem:completion:ordinary-near:balance},
and write $D_G$ for the bipartite representation of this orientation of $G$.
Then $X=V_0\setminus A$ and $Z=U_0\setminus B$,
with $X,Z$ as fixed before Claim~\ref{clm:protected:deep:ordinary}.
The size and degree bounds in \eqref{eq:protected:geometry:ordinary} and
\eqref{eq:family:protected-profiles:ordinary} give
\begin{equation*}
 \epsilon n/3\le a\le2\epsilon n,\qquad
 (\omega_{\rm est}/2)n\le|U_0|\le n,\qquad (\omega_{\rm est}/2)a\le|B|\le a.
\end{equation*}
The lower bounds for the two ratios follow from $|W|\le2\epsilon m$
and $\epsilon\le\omega_{\rm est}/100$.
For the upper bounds, subtracting the degree estimates into $T$
from those into $V$ and $I$ in \eqref{eq:family:protected-profiles:ordinary},
and using $d_{P_0}(v)\le n-1$ and $d_{P_0}(v;A)\le a$, gives
$2|U_0|/\varrho<2n$ and $2|B|/\varrho<2a$.
The lower degree bounds similarly give
$2|U_0|/\varrho\ge n/2$ and $2|B|/\varrho\ge a/2$.
Moreover,
\begingroup\displaywidowpenalty=10000
\begin{equation}
\begin{gathered}
 \delta(P_0)\ge(\delta_{C_r}+4\alpha)n,\qquad
 d_{P_0}(v)=2|U_0|/\varrho\pm \varepsilon_*n,\\
 d_{P_0}(v;A)\ge(\delta_{C_r}+4\alpha)a,\qquad
 d_{P_0}(v;A)=2|B|/\varrho\pm \varepsilon_*a\quad(v\in V_0).
\end{gathered}
\label{eq:family:cover-profiles:ordinary}
\end{equation}\endgroup
Indeed the errors after subtraction are at most
$\varepsilon_*(N+m)/4\le\varepsilon_*n$ and $\varepsilon_*m/2\le\varepsilon_*a$. Removing $T$ lowers each degree into
$V$ and into $I$ by at most $|T|\le2\epsilon m\le2\epsilon^2N$.
The initial $10\alpha$ margins leave the displayed $4\alpha$ margins.

Every edge of $\mathcal K$ is incident with $T\cup W$, so
$\mathcal K[V_0\cup U_0]=\varnothing$.
By \eqref{eq:completion:deep-output:ordinary},
$\operatorname{star}(E(F_D);A\cup B)=\varnothing$ and
$\Delta_*(F_D[V_0\cup U_0])\le C_Dh$.
Consequently
\begin{equation}
\begin{gathered}
 \Delta_*(\mathcal Q'\triangle\mathcal R[V_0\cup U_0])
 \le C_E\sqrt\xi N+C_Dh\le t_0n,\\
 \Delta_*(\operatorname{star}(\mathcal Q'\triangle\mathcal R[V_0\cup U_0];
                 A\cup B))
 \le C_E\sqrt\xi N\le t_0a.
\end{gathered}
\label{eq:completion:one-level-comparison:ordinary}
\end{equation}
We use the first bound for the packing pair $(V_0,U_0)$ and the second
for the local estimates on $(A,B;V_0,U_0)$
(Section~\ref{subsec:completion:ordinary-comparisons}).

The comparisons in
Section~\ref{subsec:completion:ordinary-comparisons}, applied to
\eqref{eq:completion:one-level-comparison:ordinary} with the local
coefficients determined by $\lambda_A$ (and $\lambda_{A,x}$ when $r=3$)
and the fixed wheel weighting $w_0$ on $(V_0,U_0)$, turn
the cuts of Lemma~\ref{lem:completion:ordinary-near:balance} on $(V',U')$,
Lemma~\ref{lem:completion:ordinary-near:packing}
and the estimates of Lemmas~\ref{lem:completion:ordinary-near:nbhd} and~\ref{lem:completion:ordinary-near:local} on
$(I',J';V',U')$ for $\mathcal R$ into the bounds
\ref{cover:ordinary:full}--\ref{cover:ordinary:triangle} for $\mathcal Q'$ below.
The balance bounds in \ref{cover:ordinary:balance} are verified
after the list.
\begin{enumerate}[label=\textup{(\roman*)}]
\item\label{cover:ordinary:full}
For every $v\in V_0$, we have $d_H(v)\ge2\omega_{\rm est}n$.
The potential configuration sums satisfy
$\widehat I_e(G,H)\ge2\omega_{\rm est}$ for
$e\in E(P_0-E(F_{\pi,\le3d}[V_0]))$, and
$\widehat T_{v,u,u'}(G,H)\ge2\omega_{\rm est}$ for
$v\in V_0$ and distinct $u,u'\in U_0$.
They are normalized and omit indicators as in
Lemma~\ref{lem:completion:ordinary-near:packing}.
The initial wheel coefficients lie in
$[\omega_{\rm est}n^{1-r},\omega_{\rm est}^{-1}n^{1-r}]$, and
$\widehat L_e(G,H)=1\pm\varepsilon_0$ for every
$e\in E(P_0-E(F_{\pi,\le3d}[V_0]))\mathbin{\dot\cup}(V_0\times U_0)$.
$H$ and $D_G$ satisfy the $(\omega_{\rm est},2\omega_{\rm est})$ large-cut
condition.
\item\label{cover:ordinary:local}
On $(A,B;V_0,U_0)$, the neighborhood bounds
\eqref{eq:completion:ordinary-neighbourhoods} hold with error $\varepsilon_1$.
Also $Z^A_{v,\{u\}}=\ell^A_v\pm \varepsilon_1$
for every $v\in A$ and $u\in U_0$.
\item\label{cover:ordinary:triangle}
When $r=3$, $|Z_{x,v}-m_{x,v}|$ and $|Z_{x,u}-m_{x,u}|$
in \eqref{eq:loads:triangular-endpoints} are at most $\varepsilon_1$
for $x\in V_0$, $v\in P_x^{\rm el}\subseteq A$ and $u\in B$,
with the fixed function $\lambda_{A,x}$.
\item\label{cover:ordinary:balance}
For $v\in V_0$, write
$b_{\mathcal Q'}(v):=d_G(v)-2d_H(v)$ and
$b_{\mathcal Q'}^{A,B}(v):=d_G(v;A)-2d_H(v;B)$.
Then $|b_{\mathcal Q'}(v)|\le\eta n$ and
$|b_{\mathcal Q'}^{A,B}(v)|\le\eta a$.
Moreover $b_{\mathcal Q'}(x)=0$ for $x\in X$ and
$r\mid d_H(z)$ for $z\in Z$.
\end{enumerate}
For $\mathcal R$, the bounds in \ref{cover:ordinary:full}--\ref{cover:ordinary:triangle}
hold with $4\omega_{\rm est}$ in place of $2\omega_{\rm est}$, the same wheel
coefficients and error $\varepsilon_*$. In the comparisons, $u_{\rm ch}$ is $t_0$
times the normalization in both bounds of
\eqref{eq:completion:one-level-comparison:ordinary}, so all normalized changes are
at most $C_{\rm ch}t_0$. Here $C_{\rm ch}t_0\le2\omega_{\rm est}$ and
$\varepsilon_*+C_{\rm ch}t_0\le\min\{\varepsilon_0,\varepsilon_1\}$ by the hierarchy.

Removing whole wheels preserves the degree identities of $\mathcal R$.
For $v\in A$, the contribution of $\mathcal K$ to $b_{\mathcal Q'}(v)$
is $-b_{\mathfrak C-D}^{T,W}(v)$, whose absolute value is
at most $(\delta_{\rm bal}+2C_{\rm cov}\xi)m\le\eta n$, by
\eqref{eq:protected:ordinary-reference-errors},
Claim~\ref{clm:protected:inner:ordinary} and $|b_D^{T,W}(v)|\le2\Delta_*(D)$.
No edge of $\mathcal K$ is incident with $X\cup Z$, so $b_{\mathcal Q'}(x)=0$
for $x\in X$ and $r\mid d_H(z)$ for $z\in Z$.
For $v\in V_0$, the partitions $I=T\mathbin{\dot\cup} A$, $J=W\mathbin{\dot\cup} B$
and the absence of edges of $F_D$ incident with $A\cup B$ give
$b_{\mathcal Q'}^{A,B}(v)=b_{\mathcal R}^{I,J}(v)
-b_{\mathcal R}^{T,W}(v)-b_{F_E}^{A,B}(v)$. Its absolute
value is at most
$2\eta_{\rm bal}m+C_{\rm cov}\sqrt\xi N\le\eta a$, by
\eqref{eq:protected:ordinary-reference-errors} and $a\ge m/2$, $m\ge\epsilon N/2$.
The removed vertices $T\cup W$ are isolated in
$\mathcal R-\mathcal K-F_E-F_D$, so restriction to $V_0,U_0$
changes none of the full degree identities.

\paragraph{Step 1: Reserving three boundary subgraphs.}
As in Step~1 of the proof of \cite[Lemma~2.7.1]{Oviedo2024Thesis}, we reserve random
subgraphs of $G[X,A]$, $H[X,B]$ and $H[A,Z]$. The approximate packing avoids them,
and Step~2 uses them to extend the edges left inside $X\cup Z$. The factors and
endpoint assignments of Step~3 then use the remaining neighbor sets, which differ
only slightly from those determined by the reserved edges, so we need sampling
results that remain valid after small changes to these sets and further edge
deletions.

For $z\in Z$ and $x\in X$, the sets $N_H(z;A)$, $N_H(x;B)$ and $N_G(x;A)$ have
at least $c_{\rm nb}a$ elements, by \ref{cover:ordinary:local},
\ref{cover:ordinary:balance} and $|B|\ge\omega_{\rm est}a/2$.
We use the families and weight formulas of the proof of
Claim~\ref{clm:protected:deep:ordinary}, with $A,B$ in place of $V,U$.
For each $z\in Z$, we use the family $\mathcal C_{\{z\}}$ on $N_H(z;A)$
with rim graph $G[A]$ and spoke graph $H[A,\{z\}]$, and compute its weights
from $\lambda_A$ with $D_A:=2|B|/\varrho$.
When $r=3$, the triangles of $\mathcal T_x$ at each $x\in X$ have
one vertex in $N_H(x;B)$ and two in $N_G(x;A)$. We use $G[A\cup\{x\}]$ and
$H[A\cup\{x\},B]$ for this family and compute its weights from $\lambda_{A,x}$.
For each such family, Lemma~\ref{lem:new:bernoulli-factor} will give
a factor on the corresponding neighbors left after Step~2. In these applications $k_{\rm f}(i)$ plays the role of $k$, where
$k_{\rm f}(z):=|N_H(z;A)|$ and $k_{\rm f}(x):=|N_H(x;B)|$, and
$c_{\rm nb}a\le k_{\rm f}(i)\le a$.
For either family, let $r_{\rm f}$ be its cycle length, and let $B_{\rm f}>1$ and
$a_{\rm f}>0$ be its coefficient bound and absorber coefficient at scale $a$ from
Lemma~\ref{lem:completion:ordinary-local-factor} or
\eqref{eq:local:triangle-weighted-family}, with the parameters fixed for $K_{\rm fac}$ or
$K_\triangle$. At scale $k_{\rm f}(i)$ the coefficient bound is
$B_{\rm f}c_{\rm nb}^{1-r_{\rm f}}$, and the absorber lower bound
$a_{\rm f}a^{r_{\rm f}^2}$ gives $a_{\rm f}k_{\rm f}(i)^{r_{\rm f}^2}$. On a fixed vertex
set there are at most $r!$ ordinary $r$-cycles and at most one triangle of
$\mathcal T_x$. Let $\eta_{\rm fr}$ and $\zeta_{\rm fac}$ be the smallest values of the
constants $\eta_0$ and $\zeta$ that Lemma~\ref{lem:new:bernoulli-factor} gives for
these inputs, over the families used. For $r\ge4$, the endpoint assignments at $x$
instead use Theorem~\ref{thm:new:fresh-candidacy}, with the constants $\eta_{\rm end}$
and $\zeta_{\rm end}$, on $H[N_G(x;A),N_H(x;B)]$ and then
Lemma~\ref{lem:pr:ordinary-endpoints}.

Set $\tau:=\gamma^4$ and $\gamma_0:=\tau^9=\gamma^{36}$, and let $\eta_{\rm pack}$ be the
constant called $\eta$ in Lemma~\ref{lem:new:relative-ordinary-packing} for the parameters
fixed for $\varepsilon_{\rm pk}$, with $\gamma_0$ playing the role of $\gamma$.
For $i\in Z$, and for $i\in X$ when $r=3$,
Lemma~\ref{lem:new:bernoulli-factor} allows at most
$\zeta_{\rm fac}\tau k_{\rm f}(i)$ insertions and deletions in total in the sampled
set, within $N_H(i;A)$ or $N_H(i;B)\mathbin{\dot\cup} N_G(i;A)$, respectively, and a forbidden
graph of maximum degree at most the same number. This bound is at least $2\zeta_*\tau a$, as
$k_{\rm f}(i)\ge c_{\rm nb}a$. For $r\ge4$ and $x\in X$,
Theorem~\ref{thm:new:fresh-candidacy} allows at most $\zeta_{\rm end}s_R(x)$
insertions and deletions in total in the two sampled sets, within $N_G(x;A)$ and
$N_H(x;B)$, and a deleted graph of maximum degree at most the same number. This bound is at least
$\zeta_*\tau a$, where
$s_R(x):=\min\{\lfloor\tau|N_G(x;A)|\rfloor,\lfloor\tau|N_H(x;B)|\rfloor\}
\ge\tau c_{\rm nb}a/2$.
Let $G_{\rm rsv}\subseteq G[X,A]$ and $H_{\rm rsv}\subseteq H[X,B]\cup H[A,Z]$ be obtained
by retaining each edge of $G[X,A]$, $H[X,B]$ and $H[A,Z]$ independently with
probability $\tau$. Thus $H_{\rm rsv}[X,B]$ and $H_{\rm rsv}[A,Z]$ are the parts of
$H_{\rm rsv}$ in $H[X,B]$ and in $H[A,Z]$.
Figure~\ref{fig:cover-down:reservoirs-and-extensions} shows these
reservoirs and their use in extending an uncovered rim edge or spoke
to an ordinary $r$-wheel.

\begin{figure}[htbp]
\centering
\begin{tikzpicture}[x=1cm,y=1cm,font=\small,
 rim/.style={circle,fill=black,inner sep=1.5pt},
 hub/.style={rectangle,fill=black,inner sep=1.8pt},
 rone/.style={blue!65!black,very thick},
 rtwo/.style={red!70!black,very thick,dashed},
 rthree/.style={green!40!black,very thick,dash dot},
 inner/.style={black!45,thick},
 prescribed/.style={black,line width=1.5pt},
 box/.style={draw,rounded corners=2pt,fill=white,minimum width=3.5cm,
             minimum height=.72cm,align=center},
 tag/.style={fill=white,inner sep=1.5pt,font=\scriptsize}]

\node at (6.65,4.45) {(a) Boundary reservoirs};
\node[font=\small] at (2.6,3.98) {Rim vertices};
\node[font=\small] at (10.7,3.98) {Hubs};
\fill[black!5,rounded corners=3pt] (.55,.4) rectangle (12.75,1.95);
\node[box] (X) at (2.6,3.35) {$X=V\setminus I$};
\node[box] (Z) at (10.7,3.35) {$Z=U\setminus J$};
\node[box] (A) at (2.6,1.35) {$A=I\setminus T$};
\node[box] (B) at (10.7,1.35) {$B=J\setminus W$};
\draw[rone] (X.south)--node[tag,left=3pt] {$G_{\rm rsv}$} (A.north);
\draw[rtwo] (X.east)--node[tag,pos=.3,above=2pt] {$H_{\rm rsv}$} (B.west);
\draw[rthree] (A.east)--node[tag,pos=.3,below=2pt] {$H_{\rm rsv}$} (Z.west);
\node[font=\scriptsize] at (6.65,.7) {$\mathcal Q'[A\cup B]$};
\node[font=\scriptsize] at (6.65,-.05)
 {The approximate packing avoids $G_{\rm rsv}$, $H_{\rm rsv}$ and $\mathcal Q'[A\cup B]$.};

\begin{scope}[shift={(3.2,-2.85)}]
\node at (0,2.12) {(b) A rim edge $xy\in G[X]$};
\coordinate (x) at (-.65,1.45);
\coordinate (y) at (-.65,.85);
\coordinate (a1) at (-.65,.1);
\coordinate (a2) at (-.65,-.5);
\coordinate (a3) at (-.65,-1.1);
\coordinate (a4) at (-.65,-1.7);
\coordinate (u) at (1.8,-.6);
\draw[inner] (a1)--(a2)--(a3)--(a4);
\foreach \v in {a1,a2,a3,a4} {\draw[inner] (\v)--(u);}
\draw[rtwo] (x)--(u) (y)--(u);
\draw[rone] (y)--(a1);
\draw[rone] (a4) .. controls (-2.3,-1.7) and (-2.3,1.45) .. (x);
\draw[prescribed] (x)--(y);
\foreach \v in {x,y,a1,a2,a3,a4} {\node[rim] at (\v) {};}
\node[hub,label={[font=\scriptsize]right:$u\in B$}] at (u) {};
\node[above right] at (x) {$x$};\node[left] at (y) {$y$};
\node[left] at (a1) {$a_1$};\node[left] at (a2) {$a_2$};
\node[left] at (a3) {$a_3$};\node[below] at (a4) {$a_4$};
\node[font=\scriptsize] at (0,-2.12) {$x,y\in X,\qquad a_1,\ldots,a_4\in A$};
\end{scope}

\begin{scope}[shift={(10.1,-2.85)}]
\node at (0,2.12) {(c) A spoke $xz\in H[X,Z]$};
\coordinate (x) at (-.65,1.45);
\coordinate (a1) at (-.65,.7);
\coordinate (a2) at (-.65,.1);
\coordinate (a3) at (-.65,-.5);
\coordinate (a4) at (-.65,-1.1);
\coordinate (a5) at (-.65,-1.7);
\coordinate (z) at (1.8,1.45);
\draw[inner] (a1)--(a2)--(a3)--(a4)--(a5);
\foreach \v in {a1,a2,a3,a4,a5} {\draw[rthree] (\v)--(z);}
\draw[rone] (x)--(a1);
\draw[rone] (a5) .. controls (-2.3,-1.7) and (-2.3,1.45) .. (x);
\draw[prescribed] (x)--(z);
\foreach \v in {x,a1,a2,a3,a4,a5} {\node[rim] at (\v) {};}
\node[hub,label={[font=\scriptsize]right:$z\in Z$}] at (z) {};
\node[above] at (x) {$x\in X$};
\node[left] at (a1) {$a_1$};\node[left] at (a2) {$a_2$};
\node[left] at (a3) {$a_3$};\node[left] at (a4) {$a_4$};
\node[below] at (a5) {$a_5$};
\node[font=\scriptsize] at (0,-2.12) {$a_1,\ldots,a_5\in A$};
\end{scope}
\end{tikzpicture}
\caption{Boundary reservoirs and extensions of uncovered edges to ordinary
$6$-wheels. In (b) and (c), the prescribed edge is bold black and
gray edges lie in $\mathcal Q'[A\cup B]$. The other edges use the
reservoirs indicated in (a).}
\label{fig:cover-down:reservoirs-and-extensions}
\end{figure}
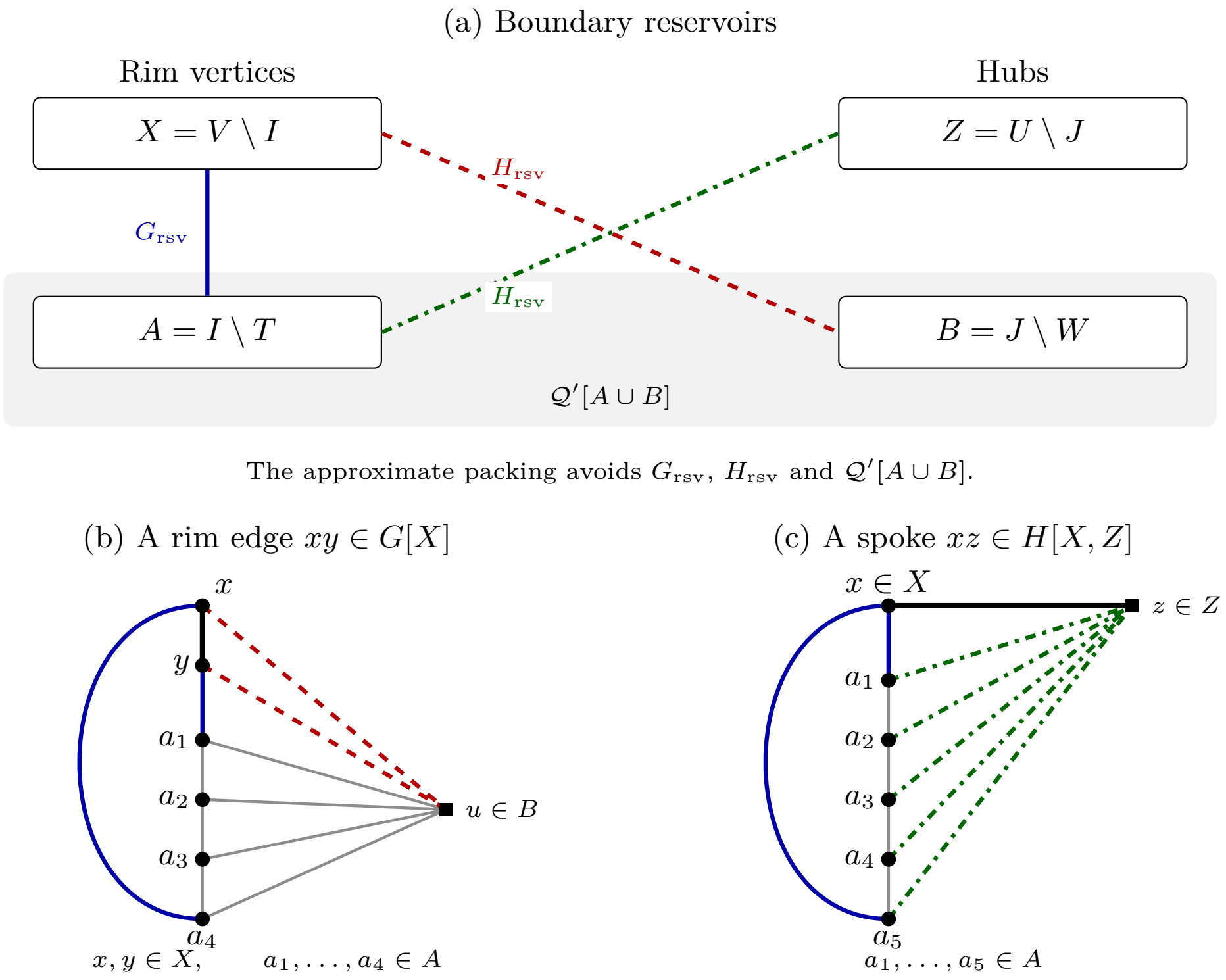

The rim-vertex choices below use the sets
\begin{equation}
\begin{aligned}
 A\cap N_{G_{\rm rsv}}(S)\cap N_G(Y)\cap N_H(u)
   &\quad(S\subseteq X,\ Y\subseteq A,\ 1\le|S|+|Y|\le2,\ u\in B),\\
 A\cap N_{G_{\rm rsv}}(S)\cap N_G(Y)\cap N_{H_{\rm rsv}}(z)
   &\quad(S\subseteq X,\ |S|\le1,\ Y\subseteq A,\
                    1\le|S|+|Y|\le2,\ z\in Z).
\end{aligned}
\label{eq:covering:sampled-extensions:ordinary}
\end{equation}
Replacing $G_{\rm rsv}$ by $G[X,A]$ and $H_{\rm rsv}$ by $H[A,Z]$ gives
the corresponding sets before sampling.
Lemma~\ref{lem:completion:local-extensions}, applied with the parameters fixed for
$\beta_*$ in $P_0$ to $\mathcal Q'$ on $(A,B)$, bounds each of their sizes below by
$\beta_*a\ge2\beta_0a$. Its hypotheses hold by \eqref{eq:protected:geometry:ordinary},
\eqref{eq:family:cover-profiles:ordinary} and \ref{cover:ordinary:local}. A vertex $v\in A$ of one of these sets before sampling remains in the sampled set if
and only if the edges $xv$ with $x\in S$ and, in the second line, the edge $vz$ are
retained. Distinct vertices $v$ use distinct edges, so the size of the sampled set is
binomial, with mean at least $2\beta_0\tau^{|S|}a$ or
$2\beta_0\tau^{|S|+1}a$, respectively, hence at least
$2\beta_0\tau^2a$.
By Chernoff's inequality (Lemma~\ref{lem:prelim:chernoff}), it is less than half its mean
with probability at most $\exp(-\beta_0\tau^2a/4)$.
A union bound over the $O(N^3)$ displayed root tuples gives size
at least $\beta_0\tau^2a$ simultaneously, including for roots
chosen later. When $S=\varnothing$ in the first line, the set is
unchanged and has size at least $2\beta_0a$.
For $e=xy\in E(G[X])$, the endpoints are $(3d,\pi)$-separated.
By \ref{cover:ordinary:local}, the second bound in
\eqref{eq:completion:ordinary-neighbourhoods} gives
\begin{equation*}
B_e:=B\cap N_H(x)\cap N_H(y),\qquad
 |B_e|=s^2|B|\pm \varepsilon_1|B|,
 \qquad |B_e|\ge s^2|B|/2.
\end{equation*}
The number of $u\in B_e$ with
$xu,yu\in E(H_{\rm rsv})$ has distribution $\operatorname{Bin}(|B_e|,\tau^2)$.
Chernoff's inequality (Lemma~\ref{lem:prelim:chernoff}) and a union
bound over the $O(N^2)$ edges give, with probability $1-o(1)$,
\begin{equation}
 |\{u\in B_e:xu,yu\in E(H_{\rm rsv})\}|\ge s^2\tau^2|B|/4.
 \label{eq:covering:sampled-hubs:ordinary}
\end{equation}
Since $|B|\ge\omega_{\rm est}a/2$ and $\beta_0\le s_*^2\omega_{\rm est}/8$, this lower
bound is at least $\beta_0\tau^2a$.

For $z\in Z$, let $A_z:=N_{H_{\rm rsv}}(z;A)$ and $B_z:=\varnothing$.
For $x\in X$, let $A_x:=N_{G_{\rm rsv}}(x;A)$ and $B_x:=N_{H_{\rm rsv}}(x;B)$.
For $i\in X\mathbin{\dot\cup} Z$, let $S_i:=A_i\cup B_i$. These sets satisfy
\begin{equation}
 |S_i|\le 3\tau a,\qquad |S_i\cap S_j|\le 3\tau^2a\ (i\ne j),
 \qquad |\{i:v\in S_i\}|\le 3\tau n.
 \label{eq:family:supports:ordinary}
\end{equation}
Their expectations are at most $2\tau a$, $2\tau^2a$ and $2\tau n$. A vertex in $S_i\cap S_j$ for distinct $i,j$
requires two distinct boundary edges to be retained.
McDiarmid's bounded-differences inequality
(Theorem~\ref{thm:prelim:bounded-differences}) and a union bound give
\eqref{eq:family:supports:ordinary} with probability $1-o(1)$.

For each $z\in Z$, Lemma~\ref{lem:completion:ordinary-local-factor}, applied with the
parameters fixed for $K_{\rm fac}$ in $P_0$ to $G[A]$ and $H[A,\{z\}]$, with $\{z\}$ playing the
role of $J$, gives the cycle weight and absorber estimates on $N_H(z;A)$ with error
$K_{\rm fac}(\varepsilon_*+6d/a)+\varepsilon_1\le\eta_{\rm fr}$. Its hypotheses hold by
\eqref{eq:family:cover-profiles:ordinary}, \ref{cover:ordinary:local},
$a/2\le D_A\le2a$ and $\Delta(F_{\pi,\le3d})\le6d$.
Thus the one-class case of Lemma~\ref{lem:new:bernoulli-factor} applies.
When $r=3$, we apply its two-class case to $\mathcal T_x$ with the classes
$N_H(x;B)$ and $N_G(x;A)$. Lemma~\ref{lem:completion:triangle-endpoint-factor},
applied with the parameters fixed for $K_\triangle$ in $P_0[A\cup\{x\}]$ to
$G[A\cup\{x\}]$ and $H[A\cup\{x\},B]$,
gives the bounds \eqref{eq:local:triangle-weighted-family} on the triangle weights
and absorber counts. Its hypotheses hold by \eqref{eq:family:cover-profiles:ordinary},
$\delta_{C_3}\ge3/4$, \ref{cover:ordinary:local}, \ref{cover:ordinary:triangle},
$|B|\ge\omega_{\rm est}a/2$ and $\Delta(F_{\pi,\le3d})\le6d$. Since $q=\varrho s$,
\begin{equation*}
 \frac{q\,d_P(x;A)}{2|B|s}=1\pm 2\varepsilon_*/\omega_{\rm est},\qquad
 2\varepsilon_*/\omega_{\rm est}+6K_\triangle d/a+\varepsilon_1
 \le\eta_{\rm fr},
\end{equation*}
so the triangles of $\mathcal T_x$ through each vertex of $N_H(x;B)\cup N_G(x;A)$
have total weight $1\pm\eta_{\rm fr}$.
As $k_{\rm f}(x)\ge c_{\rm nb}a\ge\eta a$, the balance bound gives
$|N_H(x;B)|\le|N_G(x;A)|\le4|N_H(x;B)|$,
as required in the two-class case of Lemma~\ref{lem:new:bernoulli-factor}.
Memberships in the two sampled classes use distinct edges of $H_{\rm rsv}$
and $G_{\rm rsv}$, and hence are independent. The exact ratio for the final
factor classes will follow from
\eqref{eq:completion:ordinary-boundary-divisibility}.
For $r\ge4$ and each $x\in X$, we apply Theorem~\ref{thm:new:fresh-candidacy} with the
parameters fixed for $\eta_{\rm end},\zeta_{\rm end}$ to $H[N_G(x;A),N_H(x;B)]$, with $a$, $s$,
$6d$ and $\tau$ playing the roles of $N$, $p$, $b$ and $\rho$. The five estimates in
\eqref{eq:local:ordinary-candidacy}, with $G$ and $P_0-E(F_{\pi,\le3d})$ playing the roles of $R$
and $P_{\rm el}$, follow from the first bound in
\eqref{eq:completion:ordinary-neighbourhoods} with $(S,J_0)=(\{x\},\varnothing),(\{x\},\{u\})$
and the second bound with $S=\{x\},\{x,v\},\{x,v,v'\}$.
For the last intersection, $v,v'\in N_{P_0-E(F_{\pi,\le3d})}(x;A)$ are distinct
and satisfy $vv'\notin E(F_{\pi,\le3d})$, so $\{x,v,v'\}$ is independent in $F_{\pi,\le3d}$.
Thus \ref{cover:ordinary:local} supplies them with error $\varepsilon_1$,
before the boundary edges are sampled. After division by the size of the opposite
part, which is at least $c_{\rm nb}a$, they bound both degree errors in the theorem,
and the excess over $s^2$ of the codegree of each pair $v,v'$ with
$vv'\notin E(F_{\pi,\le3d})$, by $2\varepsilon_1/c_{\rm nb}\le\eta_{\rm end}$. So the theorem's graph $J$ is a
subgraph of $F_{\pi,\le3d}$, of maximum degree at most $6d$.
There are $O(N)$ factor or endpoint applications, each with
failure probability $O(N^{-10})$, since $k_{\rm f}(i),a=\Theta(N)$.
Together with the concentration bounds for the $O(N^3)$ extension
tuples, the numbers of $u\in B_e$ with $xu,yu\in E(H_{\rm rsv})$ for $e=xy$, and the sets $S_i$, this gives simultaneous
success probability $1-o(1)$.
A degree in $G_{\rm rsv}$ or $H_{\rm rsv}$ is the sum of the indicators of
retention over the incident edges of $G[X,A]$ or of $H[X,B]\cup H[A,Z]$, respectively. The $O(n)$ indicators are independent, so the
expected degree is $\tau$ times the corresponding crossing degree. McDiarmid's bounded-differences
inequality (Theorem~\ref{thm:prelim:bounded-differences}) and a union
bound over the vertices and hubs give deviations of at most $\eta n$
for the total degrees and $\eta a$ for degrees into $A$ or $B$,
simultaneously with probability $1-o(1)$ since $a=\Theta(n)$.
We fix an outcome satisfying all these bounds.

\paragraph{Step 2: Approximate wheel packing and covering the remaining edges on $X\cup Z$.}
As in Step~2 of the proof of \cite[Lemma~2.7.1]{Oviedo2024Thesis}, we find the
approximate packing in $\mathcal Q^-:=\mathcal Q'-\mathcal Q'[A\cup B]-G_{\rm rsv}-H_{\rm rsv}$,
which avoids the reservoirs and the edges inside $A\cup B$. Write $G^-,H^-$ for its
rim and spoke graphs. Unlike there, the packing comes from the weighting $w_0$ fixed
before sampling.

Over the choice of $G_{\rm rsv}$ and $H_{\rm rsv}$, the expectation of
$b_{\mathcal Q^-}(v):=d_{G^-}(v)-2d_{H^-}(v)$ is $-\tau b_{\mathcal Q'}^{A,B}(v)$
for $v\in X$, since $b_{\mathcal Q'}(v)=0$, and
$(1-\tau)(b_{\mathcal Q'}(v)-b_{\mathcal Q'}^{A,B}(v))$ for $v\in A$.
The bounds in \ref{cover:ordinary:balance} and the degree deviations
give $|b_{\mathcal Q^-}(v)|\le C_{\rm cov}\eta n$ for all $v\in V_0$.
The removed graph satisfies
$\Delta_*(\mathcal Q'-\mathcal Q^-)\le C_{\rm cov}(\epsilon+\tau)n\le t_0n$.
By \eqref{eq:packing:ordinary-deletion} and \ref{cover:ordinary:full},
\begin{equation*}
\begin{aligned}
 \widehat I_e(G^-,H^-)&\ge2\omega_{\rm est}-C_{\rm cov}t_0\ge\omega_{\rm est}
       &&(e\in E(G^-)),\\
 \widehat T_{v,u,u'}(G^-,H^-)&\ge2\omega_{\rm est}-C_{\rm cov}t_0\ge\omega_{\rm est}
       &&(v\in V_0,\ u\ne u'\in N_{H^-}(v)).
\end{aligned}
\end{equation*}
For $e\in E(G^-)\mathbin{\dot\cup} E(H^-)$, the indicator of $e$ is one, so
$\widehat L_e(G^-,H^-)$ equals the load at $e$ of the restriction of $w_0$ to the
wheels in $(G^-,H^-)$. We apply the last line of \eqref{eq:packing:ordinary-deletion}
to the restriction of $w_0$ to the wheels in $(G,H)$, which changes neither
$\widehat L_e(G,H)$ nor $\widehat L_e(G^-,H^-)$ for these $e$. With
\ref{cover:ordinary:full}, the restriction of $w_0$ to the wheels in $(G^-,H^-)$
therefore keeps the coefficient bounds of $w_0$ and has edge-load error at most
$\varepsilon_0+C_{\rm cov}t_0\le2\varepsilon_0$.
Since $\min\{n,|U_0|\}\ge\omega_{\rm est}n/2$, Lemma~\ref{lem:pr:cut-stability} shows
that $H^-$ and $D_{G^-}$ satisfy the
$(\omega_{\rm est},2\omega_{\rm est}-2t_0/\omega_{\rm est})$ large-cut condition, and hence
the $(\omega_{\rm est},\omega_{\rm est})$ one.
We apply Lemma~\ref{lem:new:relative-ordinary-packing}, with the parameters fixed for
$\varepsilon_{\rm pk}$ and with $\gamma_0$ playing the role of $\gamma$, to $G^-,H^-$ on
$(V_0,U_0)$. Here $P_0$ and $F_{\pi,\le3d}[V_0]$ play the roles of $P$ and $F$, and
we use the restricted orientation and the restriction of $w_0$ to the wheels in
$(G^-,H^-)$. Its size condition
holds as
$(\omega_{\rm est}/2)n\le|U_0|\le n$, its balance condition as
$C_{\rm cov}\eta n\le\eta_{\rm pack}n$, and the preceding configuration, load
and cut estimates give its other hypotheses.
Let $F_{\rm ap}$ be the union of the resulting wheels. Then
\begin{equation*}
 \Delta_*(\mathcal Q^--F_{\rm ap})\le\gamma_0n,\qquad
 E(F_{\rm ap})\cap
 \bigl(E(\mathcal Q'[A\cup B])\cup E(G_{\rm rsv})\cup E(H_{\rm rsv})\bigr)
 =\varnothing.
\end{equation*}
In particular, every edge of
$(\mathcal Q'-F_{\rm ap})[X\cup Z]$ belongs to the graph
$\mathcal Q^--F_{\rm ap}$ of maximum degree at most $\gamma_0n$.

Set $\gamma_{\rm cov}:=\gamma_0^{1/3}=\gamma^{12}$. As in Claim~1 of the proof of
\cite[Lemma~2.7.1]{Oviedo2024Thesis}, we extend every edge of
$(\mathcal Q'-F_{\rm ap})[X\cup Z]$ successively to an ordinary $r$-wheel, with disjoint edge sets
and all new vertices in $A\cup B$.
In each wheel we join consecutive new rim vertices in $G[A]$ and
choose every rim edge between $X$ and $A$ from $G_{\rm rsv}$.
For a prescribed rim edge $xy$, we choose a hub $u\in B$ as in
\eqref{eq:covering:sampled-hubs:ordinary}. The rest of the rim is a path
$xv_1\cdots v_{r-2}y$ with $v_1,\ldots,v_{r-2}\in A\cap N_H(u)$.
When $r=3$, we choose $v_1$ in $A\cap N_H(u)\cap N_{G_{\rm rsv}}(x)\cap N_{G_{\rm rsv}}(y)$.
When $r\ge4$, we start with $v_1\in N_{G_{\rm rsv}}(x)$ and choose the last
internal vertex $v_{r-2}$ in $A\cap N_H(u)\cap N_G(v_{r-3})\cap N_{G_{\rm rsv}}(y)$.
For a prescribed spoke $xz$, the hub is $z$. All rim vertices except $x$
lie in $A\cap N_{H_{\rm rsv}}(z)$, and the two rim neighbors of $x$ must
also lie in $N_{G_{\rm rsv}}(x)$. The first and second families in
\eqref{eq:covering:sampled-extensions:ordinary} supply the candidates
for the rim-edge and spoke extensions, respectively.

Let $f_{\rm cov}(v)$ and $g_{\rm cov}(u)$ count previous free choices
of $v\in A$ as a rim vertex and of $u\in B$ as a hub, respectively.
We choose $v\in A$ only when $f_{\rm cov}(v)<\sqrt{\gamma_0}n$,
and $u\in B$ only when $g_{\rm cov}(u)<\sqrt{\gamma_0}n$.
There are at most $C_{\rm cov}\gamma_0n^2$ free choices, so the usage limits
exclude at most $C_{\rm cov}\sqrt{\gamma_0}n$ candidates.
The prescribed edges lie in $\mathcal Q^--F_{\rm ap}$, so each vertex in $X\cup Z$ is
incident with at most $\gamma_0n$ of them and has degree at most $r$ in each
corresponding wheel. Each vertex in $A\cup B$ is chosen at most
$\lceil\sqrt{\gamma_0}n\rceil$ times, so the union of the extension wheels chosen so
far has maximum degree at most $C_{\rm cov}\sqrt{\gamma_0}n$.
Each free choice of a hub or rim vertex needs edges to at most three vertices
already in its wheel, so edges used in earlier extensions exclude at most
$3C_{\rm cov}\sqrt{\gamma_0}n$ further candidates. Excluding rim vertices at $\pi$-distance at most $3d$
from those already in the current wheel removes $O_r(d)$ more.
As $a\ge\epsilon n/3$, we have $4C_{\rm cov}\sqrt{\gamma_0}n+O_r(d)\le\beta_0\tau^2a/2$.
Thus every choice is possible, and the union has maximum degree
at most $C_{\rm cov}\sqrt{\gamma_0}n\le \gamma_{\rm cov}n$.
Each wheel contains only its prescribed edge inside $X\cup Z$.
Let $F_{\rm cov}$ be their union and
$\mathcal Q_{\rm rem}:=\mathcal Q'-F_{\rm ap}-F_{\rm cov}$. Then
\begin{equation*}
\mathcal Q_{\rm rem}[X\cup Z]=\varnothing,\qquad
 \Delta_*(F_{\rm cov})\le \gamma_{\rm cov}n.
\end{equation*}
Write $G_{\rm rem},H_{\rm rem}$ for the rim and spoke graphs.
Removing whole ordinary $r$-wheels preserves the degree equalities
at $X$ and the hub congruences at $Z$ in \ref{cover:ordinary:balance}, giving
\begin{equation}
 r\mid |N_{H_{\rm rem}}(z;A)|\quad(z\in Z),\qquad
 |N_{G_{\rm rem}}(x;A)|=2|N_{H_{\rm rem}}(x;B)|\quad(x\in X).
 \label{eq:completion:ordinary-boundary-divisibility}
\end{equation}
Indeed, no remaining spoke joins $X$ to $Z$ and no remaining
rim edge has both endpoints in $X$.

\paragraph{Step 3: Selecting factors and endpoint assignments for the boundary.}
The boundary edges now lie in
$G_{\rm rem}[X,A]$, $H_{\rm rem}[X,B]$ and $H_{\rm rem}[A,Z]$. As in Claim~2 and the
first part of Claim~3 of the proof of \cite[Lemma~2.7.1]{Oviedo2024Thesis}, we choose
$C_r$-factors at the hubs in $Z$ and, for $r\ge4$, endpoint assignments at the rim
vertices in $X$, with disjoint edge sets. For $r=3$ we choose triangle factors at the
rim vertices in $X$ instead. Unlike there, all of them are selected together, by one application of
Lemma~\ref{lem:new:bounded-degree-selection}, and the factors come from the sampling
results of Step~1, which remain valid for the remaining neighbor sets. The exact
identities
\eqref{eq:completion:ordinary-boundary-divisibility} give the
divisibility and class sizes required for the local factors.
For $x\in X$, let $A_x':=N_{G_{\rm rem}}(x;A)$ and
$B_x':=N_{H_{\rm rem}}(x;B)$. For $z\in Z$, let
$A_z':=N_{H_{\rm rem}}(z;A)$ and $B_z':=\varnothing$.
Let $S_i':=A_i'\cup B_i'$.
Every edge of $G_{\rm rem}[X,A]-G_{\rm rsv}$, $H_{\rm rem}[X,B]-H_{\rm rsv}$
or $H_{\rm rem}[A,Z]-H_{\rm rsv}$ belongs to $\mathcal Q^--F_{\rm ap}$.
Conversely, every edge of $G_{\rm rsv}\cup H_{\rm rsv}$ absent from
$\mathcal Q_{\rm rem}$ belongs to $F_{\rm cov}$.
Hence, with $L_{\rm ch}:=C_{\rm cov}(\gamma_0+\gamma_{\rm cov})n$, we have
\begin{equation*}
|S_i'\triangle S_i|\le L_{\rm ch} \quad (i\in X\mathbin{\dot\cup} Z),\qquad |\{i:v\in S_i'\triangle S_i\}|\le L_{\rm ch} \quad (v\in A\mathbin{\dot\cup} B).
\end{equation*}
By the hierarchy and $a\ge\epsilon n/3$,
we have
$L_{\rm ch}\le\min\{\zeta_*\tau a,\tau^2a\}$.
The first display gives
\begin{equation*}
 |S_i'\cap S_j'|\le |S_i\cap S_j|+2L_{\rm ch}\quad(i\ne j),\qquad
 |\{i:v\in S_i'\}|\le|\{i:v\in S_i\}|+L_{\rm ch}.
\end{equation*}
Together with \eqref{eq:family:supports:ordinary}, these give
$|S_i'|\le4\tau a$, $|S_i'\cap S_j'|\le5\tau^2a$ for $i\ne j$,
and $|\{i:v\in S_i'\}|\le4\tau n$.
Since $A,B$ are disjoint,
$|A_i'\triangle A_i|+|B_i'\triangle B_i|=|S_i'\triangle S_i|
\le\zeta_*\tau a$, as required by the sampling results.
Also $\mathcal Q_{\rm rem}\subseteq\mathcal Q'$ ensures that the
new classes lie in the original neighbor sets in $G,H$.

For $z\in Z$, let $\mathcal F_z$ consist of the $C_r$-factors in
$G_{\rm rem}[A_z']$ for which $V(C)$ is independent in $F_{\pi,\le3d}$ for every constituent cycle $C$.
For $x\in X$ and $r=3$, let $\mathcal F_x$ consist of the factors
on $A_x'\mathbin{\dot\cup} B_x'$ from the family $\mathcal T_x$ restricted
to $G_{\rm rem},H_{\rm rem}$.
For $x\in X$ and $r\ge4$, let $\mathcal F_x$ consist of the graphs
with edge set $\{v_uu,w_uu:u\in B_x'\}$ arising from partitions
$A_x'=\dot\bigcup_{u\in B_x'}\{v_u,w_u\}$ with
$v_uu,w_uu\in E(H_{\rm rem})$ and
$\operatorname{dist}_\pi(v_u,w_u)>3d$.
Each member of $\mathcal F_i$ has all its edges inside $A\cup B$ and maximum degree at
most two. The edges at $i$ are added after the selection.

Since $F_{\rm ap}[A\cup B]=\varnothing$, we have
$\mathcal Q_{\rm rem}[A\cup B]
=\mathcal Q'[A\cup B]-F_{\rm cov}[A\cup B]$.
Let $J_{\rm int}$ be the simple graph on $A\mathbin{\dot\cup} B$ with edge set
$E(G[A])\mathbin{\dot\cup} E(H[A,B])$. Every member of $\mathcal F_i$ is a
subgraph of $J_{\rm int}[S_i']$.
We apply Lemma~\ref{lem:new:bounded-degree-selection} in $J_{\rm int}$,
with $n_S:=a+|B|$, $4$ and $p_{\rm sel}:=15\tau/\epsilon<1$ playing the roles of
$n$, $D_0$ and $p$, and with the sets $S_i'$.
Since $a\ge\epsilon n/3$ and $a\le n_S=a+|B|\le2a$,
we have $4\tau n\le p_{\rm sel}n_S$ and
$5\tau^2a\le p_{\rm sel}^2n_S$.
The bounds above on the number of sets $S_i'$ containing each vertex
and on their pairwise intersections therefore verify the membership
and intersection hypotheses.
For the last hypothesis of Lemma~\ref{lem:new:bounded-degree-selection},
fix $i\in X\mathbin{\dot\cup} Z$ and any subgraph $J_i\subseteq J_{\rm int}[S_i']$
with $\Delta(J_i)\le4p_{\rm sel}^{3/2}n_S$.
We must find $t_{\rm sel}:=\lceil4p_{\rm sel}^{3/2}n_S\rceil$
edge-disjoint members of $\mathcal F_i$ avoiding $J_i$.
At each choice, let $J_{\rm forb}$ be the union of $J_i$, the
previously chosen candidates for this $i$, and the edges of
$F_{\rm cov}$ inside $A\cup B$.
Its maximum degree is at most
$4p_{\rm sel}^{3/2}n_S+4t_{\rm sel}+\gamma_{\rm cov}n
\le40p_{\rm sel}^{3/2}a+4+\gamma_{\rm cov}n<\zeta_*\tau a$, as $n_S\le2a$.
For the choice of $G_{\rm rsv}$ and $H_{\rm rsv}$ fixed in Step~1,
Lemma~\ref{lem:new:bernoulli-factor}, with $\tau$ playing the role of $\rho$, applies at
$z\in Z$ with $N_H(z;A)$, $k_{\rm f}(z)$, $r$, $A_z$ and $A_z'$ playing the roles of
$U$, $k$, $c$, $U'$ and $U''$. At $x\in X$ when $r=3$, its two-class case applies with
$N_H(x;B)$, $N_G(x;A)$, $k_{\rm f}(x)$, $3$, $B_x\mathbin{\dot\cup} A_x$ and $B_x'\mathbin{\dot\cup} A_x'$
playing the roles of $A$, $B_1$, $k$, $c$, $U'$ and $U''$.
The bounds $|S_i'\triangle S_i|\le\zeta_*\tau a$ established above
give the required set changes, and the required divisibility and
exact class ratio follow from
\eqref{eq:completion:ordinary-boundary-divisibility}.
Applying the lemma with $J_{\rm forb}[V_{\rm phys}]$ for this
family gives a factor avoiding $J_{\rm forb}$.

For $r\ge4$ and $x\in X$, we apply Theorem~\ref{thm:new:fresh-candidacy} with the set changes
bounded above and with the deleted edge set $E(J_{\rm forb})\cap E(H[A_x',B_x'])$. Since $F_{\rm ap}$ has no edge
inside $A\cup B$ and $F_{\rm cov}[A\cup B]\subseteq J_{\rm forb}$, it gives
$H_{\rm rem}[A_x',B_x']-J_{\rm forb}[A_x',B_x']$ minimum degree at least $s_*/4$
times the size of the opposite part, and at least $(s_*/4)|P||Q|$ edges between
any $P\subseteq A_x'$ and $Q\subseteq B_x'$ with $|P|\ge(\varepsilon_{\rm ep}/2)|A_x'|$ and
$|Q|\ge(\varepsilon_{\rm ep}/2)|B_x'|$. As $|A_x'|=2|B_x'|$ by
\eqref{eq:completion:ordinary-boundary-divisibility}, and
$|B_x'|\ge|B_x|-\zeta_*\tau a\ge\tau c_{\rm nb}a-\eta a-\zeta_*\tau a\ge\tau c_{\rm nb}a/2$,
Lemma~\ref{lem:pr:ordinary-endpoints} applies to this graph with $A_x'$, $B_x'$,
$|B_x'|$, $s_*/4$, $F_{\pi,\le3d}[A_x']$ and $6d$ playing the roles of $S$, $T$, $m$,
$\lambda$, $B_0$ and $b_0$, giving the next endpoint assignment.
Lemma~\ref{lem:new:bounded-degree-selection} therefore selects one
graph $F_i\in\mathcal F_i$ for each $i\in X\mathbin{\dot\cup} Z$, with
pairwise disjoint edge sets and
$\Delta(\bigcup_iF_i)\le4p_{\rm sel}n_S\le C_{\rm cov}\tau n$.
For $z\in Z$, each cycle of $F_z$, together with its spokes to $z$,
forms an ordinary $r$-wheel. These wheels cover all remaining spokes at $z$. For a triangle $\{v,w,u\}$ in $F_x$,
adjoining $xv,xw,xu$ gives an ordinary $3$-wheel.

\paragraph{Step 4: Completing the assigned paths inside $A$.}
For $r=3$, the wheels formed from the factors in Step~3 cover all
remaining boundary edges. To construct the additional paths for $r\ge4$,
we follow the second part of Claim~3 of the proof of
\cite[Lemma~2.7.1]{Oviedo2024Thesis}. For each $x\in X$ and $u\in B_x'$,
let $v,w\in A_x'$ be the pair assigned to $u$ by $F_x$,
so $vu,wu\in E(F_x)$.
All endpoint spokes in the selected graphs $F_x$ are reserved
before any internal path vertex is chosen.
We join $v$ to $w$ by a path of length $r-2$ in $A\cap N_H(u)$.
Together with $xv,xw,xu$ and the spokes of its vertices, this gives
an ordinary $r$-wheel with hub $u$.

Each such path lies in $G[A]$, and its vertices are joined to the
assigned hub by spokes in $H[A,B]$. These two graphs are edge-disjoint
from $G_{\rm rsv}$, $H_{\rm rsv}$ and $F_{\rm ap}$.
For $r=4$, the internal vertex lies in
$A\cap N_G(v)\cap N_G(w)\cap N_H(u)$.
For $r\ge5$, successive vertices need one rim adjacency, except
for the last, which is adjacent to the preceding vertex and $w$.
Each must also be adjacent to $u$ in $H$.
Lemma~\ref{lem:completion:local-extensions}, applied as in Step~1, gives at least
$\beta_*a\ge\beta_0a$ choices in each case.
The bound on $\Delta(\bigcup_iF_i)$ implies that each endpoint and
assigned hub occurs in at most $C_{\rm cov}\tau n$ pairs.
For $t\in A$, let $f_{\rm path}(t)$ count its previous uses as an internal path
vertex. We choose $t$ in this role only while $f_{\rm path}(t)<\sqrt\tau n$.
There are $O_r(\tau n^2)$ such choices in total, so at most
$C_{\rm cov}\sqrt\tau n$ vertices have reached this limit.
Each pair contributes at most $r$ edges at any one of its two endpoints or its
hub, and each use of an internal rim vertex contributes at most three edges there.
Thus the union of the selected graphs $F_i$, $F_{\rm cov}[A\cup B]$, and the rim
edges and spokes used so far inside $A\cup B$ in Step~4 has maximum degree at most
$C_{\rm cov}\sqrt\tau n$.
We avoid all previously used edges and all reserved endpoint spokes
other than the two reserved for the current pair.
Each new path vertex needs edges to at most three vertices already in its
wheel, so the edge exclusions and the usage limit together remove at most
$4C_{\rm cov}\sqrt\tau n$ candidates. Requiring $\pi$-distance greater than $3d$
from every rim vertex already fixed for this wheel excludes $O_r(d)$ more. As $a\ge\epsilon n/3$, we have
$4C_{\rm cov}\sqrt\tau n+O_r(d)\le\beta_0a/2$, so all paths can be completed.

In both cases, let $F_{\partial}$ be the union of the wheels formed
from the factors in Step~3 and, when $r\ge4$, the wheels obtained
by completing the assigned pairs. It contains every edge of
$\mathcal Q_{\rm rem}$ incident with $X\cup Z$. Let
$F_U:=F_{\rm ap}\cup F_{\rm cov}\cup F_{\partial}$. These three graphs have pairwise
disjoint edge sets, and every edge of $\mathcal Q'$ with an endpoint in $X\cup Z$
lies in $F_U$.
Since $F_{\rm ap}$ uses no edge inside $A\cup B$, we have
$\Delta_*(F_U[A\cup B])\le \gamma_{\rm cov}n+C_{\rm cov}\sqrt\tau n\le\nu n\le\nu N$.
This proves \eqref{eq:completion:active-output:ordinary}.
\end{proof}

\begin{localclaim}\label{clm:protected:restore:ordinary}
Every edge of $\mathcal R$ with an endpoint outside $I\cup J$
belongs to $E(F_E)\cup E(F_D)\cup E(F_U)$.
The remainder $\mathcal R':=(\mathcal R-F_E-F_D-F_U)[I\cup J]$
is $r$-wheel-divisible and satisfies $\mathcal R'[T\cup W]=\mathcal R[T\cup W]$.
The edges used inside $I\cup J$ form a graph of maximum degree at most
$\gamma m$. Those among them incident with $T\cup W$ form a graph of
maximum degree at most $\sigma m$, as in \eqref{eq:family:protected-output:ordinary}.
More precisely, with $E_{\rm del}=\operatorname{star}(E(D);T\cup W)$,
\begin{equation}
 E(\mathcal R[I\cup J]-\mathcal R')
 =E_{\rm del}\mathbin{\dot\cup} E(F_U[I'\cup J']).
 \label{eq:completion:one-level-remainder:ordinary}
\end{equation}
\end{localclaim}

Figure~\ref{fig:cover-down:inner-edge-use} shows the locations of the
two edge sets in this identity.
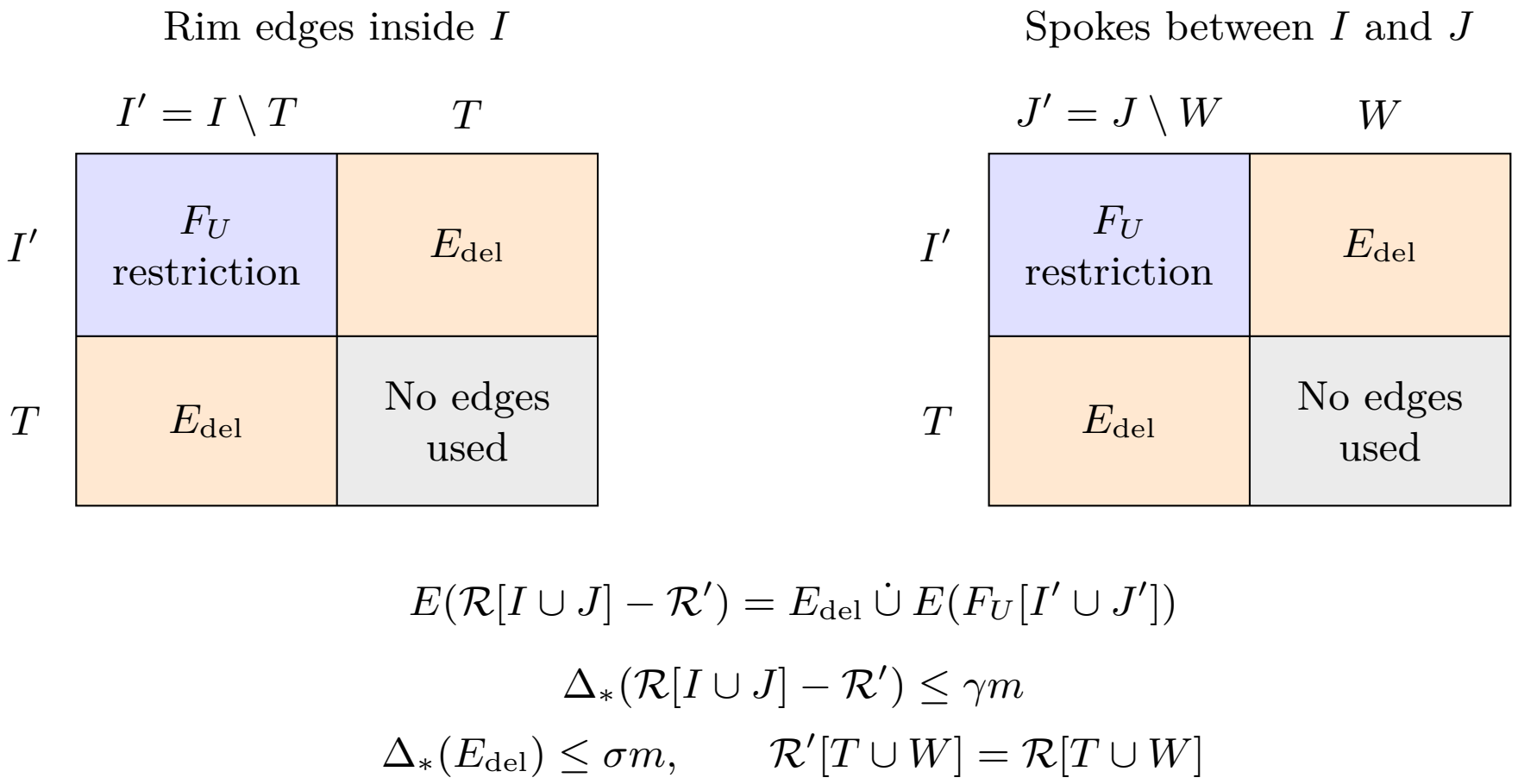
\begin{figure}[htbp]
\centering
\begin{tikzpicture}[x=1cm,y=1cm,font=\small,>=stealth,
 dot/.style={circle,fill=black,inner sep=1.5pt},
 first/.style={blue!65!black,thick},
 second/.style={red!70!black,thick,dashed},
 shared/.style={green!35!black,very thick},
 spoke/.style={black!45,thin},
 tag/.style={fill=white,inner sep=1pt,font=\scriptsize}]

\node at (2,3.65) {Rim edges inside $I$};
\node at (9,3.65) {Spokes between $I$ and $J$};
\node at (1,3) {$I'=I\setminus T$}; \node at (3,3) {$T$};
\node[anchor=east] at (-.15,2) {$I'$}; \node[anchor=east] at (-.15,.65) {$T$};
\fill[blue!12] (0,1.3) rectangle (2,2.7);
\fill[orange!18] (2,1.3) rectangle (4,2.7);
\fill[orange!18] (0,0) rectangle (2,1.3);
\fill[black!8] (2,0) rectangle (4,1.3);
\draw (0,0) rectangle (4,2.7);\draw (2,0)--(2,2.7);\draw (0,1.3)--(4,1.3);
\node[align=center] at (1,2) {$F_U$\\restriction};
\node at (3,2) {$E_{\rm del}$};\node at (1,.65) {$E_{\rm del}$};
\node[align=center] at (3,.65) {No edges\\used};
\node at (8,3) {$J'=J\setminus W$}; \node at (10,3) {$W$};
\node[anchor=east] at (6.85,2) {$I'$}; \node[anchor=east] at (6.85,.65) {$T$};
\fill[blue!12] (7,1.3) rectangle (9,2.7);
\fill[orange!18] (9,1.3) rectangle (11,2.7);
\fill[orange!18] (7,0) rectangle (9,1.3);
\fill[black!8] (9,0) rectangle (11,1.3);
\draw (7,0) rectangle (11,2.7);\draw (9,0)--(9,2.7);\draw (7,1.3)--(11,1.3);
\node[align=center] at (8,2) {$F_U$\\restriction};
\node at (10,2) {$E_{\rm del}$};\node at (8,.65) {$E_{\rm del}$};
\node[align=center] at (10,.65) {No edges\\used};
\node[align=center] at (5.5,-.75)
 {$E(\mathcal R[I\cup J]-\mathcal R')=E_{\rm del}\mathbin{\dot\cup} E(F_U[I'\cup J'])$};
\node[align=center] at (5.5,-1.65)
 {$\Delta_*(\mathcal R[I\cup J]-\mathcal R')\le\gamma m$\\[4pt]
  $\Delta_*(E_{\rm del})\le\sigma m,\qquad
    \mathcal R'[T\cup W]=\mathcal R[T\cup W]$};

\end{tikzpicture}
\caption{Edges used inside $(I,J)$ in a cover-down step.
The cells indicate the possible locations of edges in $E_{\rm del}$
and $F_U[I'\cup J']$. Among the edges used inside $(I,J)$, precisely
those in $E_{\rm del}$ have an endpoint in $T\cup W$. The graph induced
on $(T,W)$ is unchanged.}
\label{fig:cover-down:inner-edge-use}
\end{figure}

\begin{proof}
The packings avoid $\mathcal K\subseteq\mathcal R[I\cup J]$.
By Claim~\ref{clm:protected:deep:ordinary}, $F_D$ covers every edge of $\mathcal Q_0$ incident
with $T\cup W$,
while Claim~\ref{clm:protected:active:ordinary} ensures that $F_U$ covers every edge of
$\mathcal Q'$
with an endpoint outside $I'\cup J'$. All unused edges therefore lie in $\mathcal R[I\cup J]$.
Removing the ordinary $r$-wheels preserves $r$-wheel divisibility,
and the subsequent restriction to $I\cup J$ discards only isolated vertices.
Within $I\cup J$, $F_E$ uses exactly $E_{\rm del}$, $F_D$ uses no edge,
and $F_U$ uses exactly $F_U[I'\cup J']$.
This proves \eqref{eq:completion:one-level-remainder:ordinary}.
The same identity gives
$\Delta_*(\mathcal R[I\cup J]-\mathcal R')
\le C_{\rm cov}\xi m+\nu N\le(C_{\rm cov}\xi+2\nu/\epsilon)m\le\gamma m/50<\gamma m$,
since $m\ge\epsilon N/2$, $C_{\rm cov}\xi\le\gamma/100$ and $\nu=\gamma\epsilon/200$.
Among the edges of $\mathcal R[I\cup J]-\mathcal R'$, those
incident with $T\cup W$ are exactly $E_{\rm del}$, with
$\Delta_*(E_{\rm del})\le C_{\rm cov}\xi m\le\sigma m$.
Finally, $D[T\cup W]=\varnothing$ gives $\mathcal R[T\cup W]\subseteq\mathcal K$, which
no packing uses, so $\mathcal R'[T\cup W]=\mathcal R[T\cup W]$.
\end{proof}
Let $\mathcal P$ be the union of $\mathcal P_E$, $\mathcal P_D$ and the packing of
Claim~\ref{clm:protected:active:ordinary}. By
Claim~\ref{clm:protected:restore:ordinary}, $\mathcal P$ and $\mathcal R'$ are
as required in the lemma.
\end{proof}

\section{The marked cover-down step}
\label{sec:completion:marked-cover-down}
This section proves the cover-down step for marked wheels,
Lemma~\ref{lem:completion:marked-cover-down}, from four lemmas whose proofs are in
Section~\ref{subsec:completion:marked-proofs}. The proof of
Lemma~\ref{lem:completion:marked-vortex} applies the step once at each level of the
vortex except the last. As in
Section~\ref{sec:completion:ordinary-cover-down}, the step concerns three nested pairs
$(V,U)\supseteq(I,J)\supseteq(T,W)$ of rim-vertex and hub sets. In the iteration the
first two are consecutive levels of the vortex, and the third is the next level, or the
empty pair at the last step.

\begin{setting}[One marked cover-down step]
\label{set:completion:marked-step}
Let $c\ge8$ be an integer, let $0<\alpha_0<1/2$, $0<\varrho_*\le1$ and
$0<s_*\le1/100$, and suppose that
\begin{equation}
 0<\delta\ll\sigma\ll\gamma\ll\epsilon\ll\alpha_0,\varrho_*,s_*,1/c.
 \label{eq:completion:marked-step-hierarchy}
\end{equation}
Let $d\ge2$ and $N\ge1$ be integers with $1/N\ll1/d,\delta$.
Let $P$ be a simple graph on $V$, where $|V|=N$, let $U$ be disjoint from $V$, and let
$T\subseteq I\subseteq V$ and $W\subseteq J\subseteq U$. Write $M:=|U|$ and $m:=|I|$.
Let $\varrho\in[\varrho_*,1]$ and $s\in[s_*,1/100]$, let $t:=s/(c-1)$, and let
$a_u,b_u\ge0$ such that $t+a_u\le1/8$ and $s+b_u\le1-(1+1/d)(t+a_u)$ for all $u\in U$.
Let $\pi$ be a permutation of
$V$ such that $L_\pi>10d$, $\pi(I)=I$ and $\pi(T)=T$. Assume that
\begin{equation}
 \varrho_*N/8\le M\le N,\qquad \epsilon N/2\le m\le\epsilon N,\qquad
 \varrho_*m/8\le|J|\le m,\qquad |T|+|W|\le2\epsilon m,
 \label{eq:protected:geometry:marked}
\end{equation}
and that every $v\in V$ satisfies
\begin{equation}
\begin{gathered}
 d_P(v)=2M/\varrho\pm\delta N,\qquad
 d_P(v;I)=2|J|/\varrho\pm\delta m,\qquad
 d_P(v;T)=2|W|/\varrho\pm\delta m,\\
 d_P(v)\ge(1/2+\alpha_0/2)N,\qquad
 d_P(v;I)\ge(1/2+\alpha_0/2)m.
\end{gathered}
 \label{eq:family:protected-profiles:marked}
\end{equation}
Let $\mathcal B$ be the marked random completion subgraph on $(P,V,U,\pi)$ with parameters
$c,\varrho,s,d,(a_u),(b_u)$.
\end{setting}

\begin{lemma}[Marked cover-down step]
\label{lem:completion:marked-cover-down}
There is an integer $c_0\ge8$, depending only on $\alpha_0$, $\varrho_*$ and $s_*$, such
that the following holds in Setting~\ref{set:completion:marked-step} whenever
$c\ge c_0$. With probability at least $1-N^{-1/2}$, the following holds. Let
$\mathcal R$ be a physically injective, marked $c$-wheel-divisible completion host
on $(P,V,U,\pi)$ with separation parameter $d$ such that
\begin{equation}
 \Delta_*(\mathcal R\triangle\mathcal B)\le\gamma N,\qquad
 \Delta_*\bigl(\operatorname{star}(\mathcal R\triangle\mathcal B;I\cup J)\bigr)\le\sigma N,
 \qquad \mathcal R[I\cup J]=\mathcal B[I\cup J].
 \label{eq:completion:marked-step:close}
\end{equation}
Then there are a packing $\mathcal P$ of marked $c$-wheels in $\mathcal R$ and a
marked $c$-wheel-divisible typed extended subgraph
$\mathcal R'\subseteq\mathcal R[I\cup J]$ on $(I,J,\pi|_I)$ such that
$E(\mathcal R')=E(\mathcal R)\setminus\bigcup_{W(C,u)\in\mathcal P}E(W(C,u))$ and
\begin{equation}
 \Delta_*(\mathcal R[I\cup J]-\mathcal R')\le\gamma m,\qquad
 \Delta_*\bigl(\operatorname{star}(\mathcal R[I\cup J]-\mathcal R';T\cup W)\bigr)\le\sigma m,
 \qquad \mathcal R'[T\cup W]=\mathcal R[T\cup W].
 \label{eq:family:protected-output:marked}
\end{equation}
\end{lemma}

In \eqref{eq:completion:marked-step:close} and
\eqref{eq:family:protected-output:marked} the stars select the typed rim arcs and
spokes with an auxiliary endpoint in $I\cup J$ and in $T\cup W$, respectively. By
\eqref{eq:family:protected-output:marked} and
$\mathcal R[I\cup J]=\mathcal B[I\cup J]$, the remainder $\mathcal R'$ satisfies
\eqref{eq:completion:marked-step:close} one level deeper, with $(I,J)$, $(T,W)$,
$m$ and $\mathcal B[I\cup J]$ playing the roles of $(V,U)$, $(I,J)$, $N$ and $\mathcal B$.

\subsection{Plan of the proof}
\label{subsec:completion:marked-plan}
The proof uses four lemmas on the marked completion hosts $\mathcal R$ satisfying
\eqref{eq:completion:marked-step:close}
(Lemmas~\ref{lem:completion:marked-near:balance}--\ref{lem:completion:marked-near:packing}
below), which are proved in Section~\ref{subsec:completion:marked-proofs}. With high
probability their estimates hold for $\mathcal B$ in a stronger form
(Sections~\ref{subsec:completion:reference-estimates}
and~\ref{subsec:completion:marked-proofs}), and
Section~\ref{subsec:completion:marked-comparisons} shows that they change little when
few typed rim arcs and spokes are changed at each vertex and hub. The bounds on the restricted
balances in Lemma~\ref{lem:completion:marked-near:balance} are smaller, and come from the
second bound and the equality in \eqref{eq:completion:marked-step:close} instead. Given these lemmas,
Section~\ref{subsec:completion:marked-packing} constructs the packing in four claims.

The first claim chooses a sparse subgraph $D$ of $\mathcal R[I\cup J]$ with
$D[T\cup W]=\varnothing$ such that $\mathcal R[I\cup J]-D$ is marked
$c$-wheel-divisible. The second covers the arcs and spokes of $D$ with an auxiliary
endpoint in $T\cup W$ and all arcs and spokes between $T\cup W$ and the outside of
$I\cup J$, using no other arcs or spokes inside $I\cup J$. The third covers the
remaining arcs and spokes with an auxiliary endpoint outside $I\cup J$, and the fourth
checks the conclusions. The four claims correspond to those in the proof of
Lemma~\ref{lem:completion:ordinary-cover-down}. The additional work includes keeping marked $c$-wheel
divisibility, keeping the $(c-1):1$ ratio of unmarked to marked spokes when
choosing factors, choosing endpoint assignments and path extensions with
exactly one marked arc per wheel and no repeated physical edge, and counting together the free choices of $v$ and of $\pi^{-1}(v)$ as auxiliary rim vertices in the greedy constructions, since a type-$K$ arc ending at $\pi^{-1}(v)$ represents
an edge at $v$.

\paragraph{Notation and constants for the proof.}
Throughout the proof, $R^0_{\mathcal R}$, $R^K_{\mathcal R}$, $H^0_{\mathcal R}$ and
$H^K_{\mathcal R}$ denote the typed rim and spoke graphs of a marked completion host $\mathcal R$. Let $p:=\varrho s/2$
and $p_K:=\varrho t/2$ be as in \eqref{eq:family:marked-probabilities}, set
$(p_0,s_0,s_K):=(p,s,t)$ as in Lemma~\ref{lem:completion:marked-local-extensions}, and write $V':=V\setminus T$, $U':=U\setminus W$,
$I':=I\setminus T$, $J':=J\setminus W$ and $n':=|V'|$.
Recall from \eqref{eq:endpoints:potential-rims} that
$\overline R^0$ and $\overline R^K$ consist of the arcs $x\to y$ on $V$ with
$\operatorname{dist}_\pi(x,y)>3d$ and, respectively, $xy\in E(P)$ and
$x\pi(y)\in E(P)$.
For\phantomsection\label{gls:restricted-balance-differences:marked} a marked completion host $\mathcal Q$ with typed rim and spoke graphs $R^0,R^K,H^0,H^K$,
let $R:=R^0\mathbin{\dot\cup} R^K$ and $H:=H^0\mathbin{\dot\cup} H^K$. For $A\subseteq V$,
$B\subseteq U$ and all $v\in V$ and $u\in U$, let
\begin{equation}
\begin{aligned}
 a^{+,A,B}(v)&:=d_R^+(v;A)-d_H(v;B),&
 a^{-,A,B}(v)&:=d_R^-(v;A)-d_H(v;B),\\
 a^{K,A,B}(v)&:=d_{R^K}^-(v;A)-d_{H^K}(v;B),&
 a^{{\rm hub},A}(u)&:=d_{H^0}(u;A)-(c-1)d_{H^K}(u;A).
\end{aligned}
\label{eq:completion:marked-differences}
\end{equation}
For $A=V$ and $B=U$ these are the four balance differences of
Definition~\ref{def:marked-wheel-divisibility}:
$a^+=a^{+,V,U}$, $a^-=a^{-,V,U}$, $a^K=a^{K,V,U}$ and $a^{\rm hub}=a^{{\rm hub},V}$.
When we need to indicate the marked completion host, we add it as a subscript, as in $a_{\mathcal Q}^{+,A,B}$ and
$a_{\mathcal Q}^{{\rm hub},A}$.
Neighborhoods, cycle loads and cycle counts are estimated on two domains $(A,B;X,Y)$.
Here we count neighbors in $A$ (rim vertices) or $B$ (hubs) of roots in $X$ and $Y$:
\begin{equation}
\begin{array}{l|cc}
 &\text{rim vertices and hubs }(A,B)&\text{vertex and hub roots in }(X,Y)\\\hline
 \text{whole graph}&(V,U)&(V,U)\\
 \text{boundary extensions}&(I',J')&(V',U')
\end{array}
\label{eq:completion:marked-local-domains}
\end{equation}
For example, in the second row we count the neighbors of each spoke type in
$I'$ of each hub $u\in U'$, including hubs outside $J'$. The first domain
serves the wheels meeting $T\cup W$ and gives the spoke estimates for the
approximate packing, and the second serves the covering of the
remaining edges with an auxiliary endpoint outside $I\cup J$. The loads
and counts \eqref{eq:protected:marked-local-loads} are used for the hub factors
(Lemmas~\ref{lem:new:bernoulli-factor}, \ref{lem:local:marked-hub-absorbers}
and~\ref{lem:completion:marked-hub-factor}), and the neighborhood estimates
\eqref{eq:completion:marked-spoke-intersections}--\eqref{eq:completion:marked-hub-intersections}
also for the endpoint assignments and path extensions
(Lemma~\ref{lem:new:marked-endpoint-counts}, Theorem~\ref{thm:new:fresh-candidacy}
and Lemma~\ref{lem:completion:marked-local-extensions}).

Set $\alpha:=\alpha_0/40$ and $p_{\rm rim}:=\varrho_*s_*/2$. Let $c_{\rm cap}$ be the
constant $c_0$ of Theorem~\ref{thm:capacity:marked-numerical} for $\alpha/4$ and
$p_{\rm rim}$, and set
$c_0:=\max\{8,c_{\rm succ}(\alpha/4),\lceil c_{\rm cap}\rceil\}$, with $c_{\rm succ}$ from
Theorem~\ref{thm:four:successor-kernel}. This is the integer $c_0$ of
Lemma~\ref{lem:completion:marked-cover-down} and of the lemmas below, and it depends
only on $\alpha_0$, $\varrho_*$ and $s_*$. For $c\ge c_0$, the lemmas involve a constant
$\omega_{\rm est}>0$, which depends only on $c$, $\alpha_0$, $\varrho_*$ and $s_*$ and is
specified at the beginning of Section~\ref{subsec:completion:marked-proofs}. Apart from
these lemmas, this section uses that
$\omega_{\rm est}\le\min\{\varrho_*/8,s_*/(c-1)\}$. We choose constants
$\delta_{\rm bal}$, $\eta_{\rm bal}$ and $\varepsilon_*$ with
\begin{equation}
 \delta\ll\delta_{\rm bal}\ll\sigma\ll\eta_{\rm bal}\ll\gamma\ll\epsilon\ll\varepsilon_*
 \ll\omega_{\rm est},\alpha_0,\varrho_*,s_*,1/c.
 \label{eq:completion:marked-near-hierarchy}
\end{equation}
\begin{lemma}
\label{lem:completion:marked-near:balance}
In Setting~\ref{set:completion:marked-step} with $c\ge c_0$, with probability at least
$1-N^{-1/2}/4$ every marked completion host
$\mathcal R$ on $(P,V,U,\pi)$ with separation parameter $d$ satisfying
\eqref{eq:completion:marked-step:close} has the following properties.
\begin{enumerate}[label=\textup{(\roman*)}]
\item For the differences \eqref{eq:completion:marked-differences} of $\mathcal R$,
write\phantomsection\label{gls:restricted-balance-differences:norm}
\begin{equation*}
 \|\mathbf a_{\mathcal R}^{A,B}\|_{X,Y}
 :=\max\{\max_{v\in X,\,j\in\{+,-,K\}}|a_{\mathcal R}^{j,A,B}(v)|,
          \max_{u\in Y}|a_{\mathcal R}^{{\rm hub},A}(u)|\}.
\end{equation*}
Then
\begin{equation}
\begin{aligned}
 \max\{\|\mathbf a_{\mathcal R}^{I,J}\|_{V,U},\|\mathbf a_{\mathcal R}^{T,W}\|_{V,U}\}
 &\le\eta_{\rm bal}m,\\
 \max\{\|\mathbf a_{\mathcal R}^{I,J}\|_{I,J},\|\mathbf a_{\mathcal R}^{T,W}\|_{I,J}\}
 &\le\delta_{\rm bal}m.
\end{aligned}
\label{eq:protected:marked-reference-errors}
\end{equation}
\item Set $\delta_{\rm cut}:=\min\{\alpha/64,p/128\}$ and $h_{\rm cut}:=\alpha p/64$. In a row of the
following table with restriction $(A,B)$, the entry $R^j$ denotes the bipartite
representation of $R^j_{\mathcal R}[A]$ on $(A_{\rm out},A_{\rm in})$, and $H^j$ denotes
the spoke graph $H^j_{\mathcal R}[A,B]$ on $(A,B)$. Each graph satisfies the large-cut
condition~\eqref{eq:cuts:large} with the stated parameters:
\begin{equation}
\begin{array}{c|c|c}
 \text{graphs}&\text{restriction}&\text{parameters}\\\hline
 R^0,R^K,H^{0},H^{K}&(V',U')&(\omega_{\rm est},4\omega_{\rm est})\\
 R^0,R^K,H^{0},H^{K}&(I,J)&(\omega_{\rm est},2\omega_{\rm est})\\
 R^0&(V',U')&(\delta_{\rm cut},8h_{\rm cut})
\end{array}
\label{eq:protected:marked-cut-data}
\end{equation}
\end{enumerate}
\end{lemma}

\begin{lemma}
\label{lem:completion:marked-near:nbhd}
In Setting~\ref{set:completion:marked-step} with $c\ge c_0$, with probability at least
$1-N^{-1/2}/4$ every $\mathcal R$ as in
Lemma~\ref{lem:completion:marked-near:balance} has the following properties on both
domains $(A,B;X,Y)$ in \eqref{eq:completion:marked-local-domains}, where $a:=|A|$.
For every $j\in\{0,K\}$ and $J_j\subseteq Y$ with $|J_j|\le3$,
\begin{equation}
 |A\cap N_{H^j_{\mathcal R}}(J_j)|=s_j^{|J_j|}a\pm \varepsilon_*a.
 \label{eq:completion:marked-spoke-intersections}
\end{equation}
The rim neighborhoods satisfy
\begin{equation}
\begin{aligned}
 |A\cap N_{R^\tau_{\mathcal R}}^{e}(x)\cap N_{H^j_{\mathcal R}}(J_j)|&=p_\tau s_j^{|J_j|}|A\cap N_{\overline R^\tau}^{e}(x)|\pm \varepsilon_*a,\\
 |A\cap N_{R^0_{\mathcal R}}^{+}(x)\cap N_{R^0_{\mathcal R}}^{-}(y)\cap N_{H^0_{\mathcal R}}(u)|&=p^2s|A\cap N_{\overline R^0}^{+}(x) \cap N_{\overline R^0}^{-}(y)|\pm \varepsilon_*a,\\
 |A\cap N_{R^0_{\mathcal R}}^{+}(x)\cap N_{R^K_{\mathcal R}}^{-}(y)\cap N_{H^0_{\mathcal R}}(u)|&=p\,p_K\,s|A\cap N_{\overline R^0}^{+}(x) \cap N_{\overline R^K}^{-}(y)|\pm \varepsilon_*a.
\end{aligned}
\label{eq:completion:marked-row-patterns}
\end{equation}
In the first line, $x\in X$, $J_j\subseteq Y$ with $|J_j|\le1$, and
$(\tau,e,j)\in\{(0,+,0),(0,-,0),(K,-,0),(K,+,K)\}$.
In the other two, $x,y\in X$ and $u\in Y$, with $x\ne y$ in the second line and
$x\ne\pi(y)$ in the third, so that the two physical edges are distinct.
For all disjoint $S_0,S_K\subseteq X$ with $(3d,\pi)$-separated union
and $|S_0|+|S_K|\le3$,
\begin{equation}
 |B\cap N_{H^0_{\mathcal R}}(S_0)\cap N_{H^K_{\mathcal R}}(S_K)|=s^{|S_0|}t^{|S_K|}|B|\pm \varepsilon_*|B|.
 \label{eq:completion:marked-hub-intersections}
\end{equation}
\end{lemma}

\begin{lemma}
\label{lem:completion:marked-near:local}
In Setting~\ref{set:completion:marked-step} with $c\ge c_0$, for each of the two domains
$(A,B;X,Y)$ in \eqref{eq:completion:marked-local-domains}, set $a:=|A|$ and let
$\mathcal C^K_{c,3d}(P;A)$ be the family of typed cycles in
\eqref{eq:completion:parent-marked-cycles}. There are weightings $\omega_A$ on
$\mathcal C^K_{c,3d}(P;A)$ with
$\omega_{\rm est}a^{1-c}\le\omega_A(C)\le\omega_{\rm est}^{-1}a^{1-c}$ such that with
probability at least $1-N^{-1/2}/4$ every $\mathcal R$ as in
Lemma~\ref{lem:completion:marked-near:balance} has the following property on both
domains.
\begin{subequations}\label{eq:protected:marked-local-loads}
Let $\widehat Z^A_{v,u,j}$ be the potential vertex load
\eqref{eq:loads:marked-local-potential} of $\mathcal R$ with $\omega_{A,u}:=\omega_A$,
and let $\mathcal C^A(u)$ and $\mathcal F_j^A(v,v';u)$ be the one-hub cycle and path
families of $\mathcal R$ defined in Section~\ref{subsec:loads:marked-local}. Then
\begin{equation}
 \widehat Z^A_{v,u,j}=1\pm\varepsilon_*\qquad(v\in A,\ u\in Y,\ j\in\{0,K\}),
\end{equation}
\begin{equation}\label{eq:protected:marked-one-hub-cycle-count}
 |\mathcal C^A(u)|\ge\omega_{\rm est}a^c\qquad(u\in Y),
\end{equation}
\begin{equation}\label{eq:protected:marked-one-hub-path-count}
 |\mathcal F_j^A(v,v';u)|\ge\omega_{\rm est}a^{c-1}
 \qquad(v\ne v'\in A,\ u\in Y,\ j\in\{0,K\}).
\end{equation}
\end{subequations}
\end{lemma}

For\phantomsection\label{gls:potential-compatible-hub-count} a typed extended graph $\mathcal Q=(R^0,R^K,H^0,H^K)$ on $(V,U,\pi)$ and a marked directed
cycle $C$ on $V$, let
\begin{equation*}
\widehat U_C(\mathcal Q):=\{u\in U:vu\in E(H^{t_C(v)})\text{ for every }v\in V(C)\}
\end{equation*}
be the set of hubs at which $C$ has the prescribed spokes, regardless of
which rim arcs lie in $\mathcal Q$. If $C\in\mathcal C^K_{c,b}(R)$ as in
Definition~\ref{def:marked:common-paths}, then $\widehat U_C(\mathcal Q)$ is the set $U_C$ of
compatible hubs. We write $\widehat U_C$ when $\mathcal Q$ is fixed.

\begin{lemma}
\label{lem:completion:marked-near:packing}
In Setting~\ref{set:completion:marked-step} with $c\ge c_0$, let $\mathcal C^K_{c,3d}(P;V')$ be
the family \eqref{eq:completion:parent-marked-cycles} with $A=V'$, and set
$D':=2|U'|/\varrho$ and $\alpha_c:=\alpha/4$. There are coefficients
$w_0(W(C,u))>0$ for $C\in\mathcal C^K_{c,3d}(P;V')$ and $u\in U'$ with
\begin{equation}
\begin{aligned}
 w_0(W(C,u))&=w_0(W(C,u'))
       &&(C\in\mathcal C^K_{c,3d}(P;V'),\ u,u'\in U'),\\
 \omega_{\rm est}(n')^{1-c}\le w_0(W(C,u))
       &\le\omega_{\rm est}^{-1}(n')^{1-c}
       &&(C\in\mathcal C^K_{c,3d}(P;V'),\ u\in U'),
\end{aligned}
 \label{eq:protected:marked-weight-data}
\end{equation}
such that with probability at least $1-N^{-1/2}/4$ every $\mathcal R$ as in
Lemma~\ref{lem:completion:marked-near:balance} satisfies the following bounds in
$\mathcal R[V'\cup U']$.
\begin{subequations}\label{eq:protected:marked-full-data}
For $v\in V'$ and distinct $x,y\in V'$,
\begin{equation}
\begin{gathered}
 d^\pm_{R^0_{\mathcal R}}(v;V')=pD'\pm \varepsilon_*n',\qquad
 d^\pm_{R^K_{\mathcal R}}(v;V')=pD'/(c-1)\pm \varepsilon_*n',\\
 |N^+_{R^0_{\mathcal R}}(x;V')\cap N^-_{R^0_{\mathcal R}}(y;V')|
 \ge8\alpha_cp^2n'.
 \label{eq:protected:marked-rim-data}
\end{gathered}
\end{equation}
In the remaining bounds, Definitions~\ref{def:marked:potential-loads}
and~\ref{def:marked:common-paths} and the set $\widehat U_C$ are applied with the following objects and parameters,
of which $P$ and $\mathcal W_0$ occur only in Definition~\ref{def:marked:potential-loads}.
\begin{center}
\begin{tabular}{r|cccccc}
object/parameter & $V'$ & $U'$ & $P[V']$ & $\pi|_{V'}$ & $3d$ & $\{W(C,u):C\in\mathcal C^K_{c,3d}(P;V'),\ u\in U'\}$\\\hline
playing the role of & $V$ & $U$ & $P$ & $\pi$ & $b$ & $\mathcal W_0$
\end{tabular}
\end{center}
The counts and families of these definitions satisfy
\begin{equation}
\begin{aligned}
 |\widehat U_C|&\ge8\omega_{\rm est}n'
       &&(C\in\mathcal C^K_{c,3d}(P;V')),\\
 |\mathcal C(u,u')|&\ge8\omega_{\rm est}(n')^c
       &&(u\ne u'\in U'),\\
 |\mathcal F_j(v,v';u,u')|&\ge8\omega_{\rm est}(n')^{c-1}
       &&(v\ne v'\in V',\ u\ne u'\in U',\ j\in\{0,K\}),
\end{aligned}
 \label{eq:protected:marked-extension-data}
\end{equation}
and the potential loads \eqref{eq:loads:marked-potential-seed} with the weighting
$w_0$ satisfy
\begin{equation}
 \widehat L_e=1\pm \varepsilon_*
 \quad(e\in\mathfrak E^{\rm mark}(V',U')).
\end{equation}
\end{subequations}
Here $e$ ranges over the set $\mathfrak E^{\rm mark}(V',U')$ of
Definition~\ref{def:completion:marked-host}, which consists of the typed arcs of
$\overline R^0[V']$ and $\overline R^K[V']$ and all spokes of either type between $V'$
and $U'$.
\end{lemma}

In Lemmas~\ref{lem:completion:marked-near:balance}--\ref{lem:completion:marked-near:packing},
the weightings do not depend on the random completion subgraph,
and the roots range over all the indicated vertices and hubs, also when a root arc or
spoke is absent.

\subsection{Stability under edge changes}
\label{subsec:completion:marked-comparisons}
We now bound how much the quantities in
Lemmas~\ref{lem:completion:marked-near:balance}--\ref{lem:completion:marked-near:packing}
can change
when typed rim arcs and spokes are added or removed.
Section~\ref{subsec:completion:marked-proofs} uses these bounds to carry the estimates
from the random completion subgraph to the completion hosts close to it, and the packing in
Section~\ref{subsec:completion:marked-packing} uses them after its first
packings. The local loads use fixed cycle weights, and the packing loads use
fixed wheel weights. Both are weighted sums of products of membership
indicators with the root indicator omitted.

Let $c\ge8$ be an integer and let $0<\kappa\le1$ and $B_{\omega}>0$.
Let $\mathcal Q=(R^0,R^K,H^0,H^K)$ and
$\widetilde{\mathcal Q}=(\widetilde R^0,\widetilde R^K,\widetilde H^0,\widetilde H^K)$
be marked completion hosts on the same $(P,V,U,\pi)$, with the same
separation parameter $d$, and suppose
$\Delta_*(\mathcal Q\triangle\widetilde{\mathcal Q})\le u_{\rm ch}$, where
$u_{\rm ch}\ge0$. Here $\mathcal Q\triangle\widetilde{\mathcal Q}$ is the set of
changed typed rim arcs and spokes of
Section~\ref{subsec:pr:representations}, so
$d_{\rm aux}(z;\mathcal Q\triangle\widetilde{\mathcal Q})\le u_{\rm ch}$ and
$d_{\rm phys}(z;\mathcal Q\triangle\widetilde{\mathcal Q})\le u_{\rm ch}$ for every
$z\in V\cup U$. A\phantomsection\label{gls:local-tuples-and-packing-pairs:marked} \emph{local tuple} $(A,B;X,Y)$ has $A\subseteq X\subseteq V$ and
$B\subseteq Y\subseteq U$, and a \emph{packing pair} $(A,B)$ has $A\subseteq V$
and $B\subseteq U$.

For each local tuple or packing pair considered below,
write $a:=|A|>0$ and assume $\pi(A)=A$ and $\kappa a/2\le|B|\le2a$.
Recall from \eqref{eq:completion:parent-marked-cycles}
that $\mathcal C^K_{c,3d}(P;A)$ is the fixed family of typed directed
$c$-cycles on $A$ with one type-$K$ arc, a $(3d,\pi)$-separated
vertex set and distinct physical edges in $P$.
On a local tuple, both graphs use the same fixed nonnegative functions
$\omega_{A,u}$ on $\mathcal C^K_{c,3d}(P;A)$, one for each $u\in Y$, in the local loads
$\widehat Z^A_{v,u,j}$ of \eqref{eq:loads:marked-local-potential}. On a packing
pair, both use the same fixed nonnegative function $w_0$ on
$\{W(C,u):C\in\mathcal C^K_{c,3d}(P;A),\ u\in B\}$ in the packing loads $\widehat L_e$ of
\eqref{eq:loads:marked-potential-seed}. All these coefficients are at most
$B_{\omega}a^{1-c}$. The other counts and families are those of
Lemmas~\ref{lem:completion:marked-near:nbhd} and~\ref{lem:completion:marked-near:local} on a local tuple and those
of Lemma~\ref{lem:completion:marked-near:packing} with $(A,B)$ in place of $(V',U')$ on a
packing pair, evaluated separately in $\mathcal Q$ and $\widetilde{\mathcal Q}$.
In particular, the common-path families require neither the root spokes nor a
separation between $v$ and $v'$, and $\widehat U_C$ ignores the rim arcs of $C$.
The roots range over the sets in Lemmas~\ref{lem:completion:marked-near:nbhd} and~\ref{lem:completion:marked-near:local}
and in Lemma~\ref{lem:completion:marked-near:packing} with this substitution, and the root $e$ of $\widehat L_e$ ranges
over all of $\mathfrak E^{\rm mark}(A,B)$, whether it is present in both graphs,
in only one, or in neither. With these root ranges, there is a constant
$C_{\rm ch}=C_{\rm ch}(c,\kappa,B_{\omega})$, given in
\eqref{eq:completion:marked-change-constant}, for which
\begin{equation}
\begin{array}{c|c}
 \text{quantity being compared}&\text{bound on the change}\\\hline
 \widehat Z^A_{v,u,j},\ \widehat L_e&C_{\rm ch}u_{\rm ch}/a\\
 a^{-c}|\mathcal C^A(u)|,\ a^{-c}|\mathcal C(u,u')|&C_{\rm ch}u_{\rm ch}/a\\
 a^{1-c}|\mathcal F_j^A(v,v';u)|,\ a^{1-c}|\mathcal F_j(v,v';u,u')|&C_{\rm ch}u_{\rm ch}/a\\
 \text{neighborhood counts divided by }a\text{ or }|B|&C_{\rm ch}u_{\rm ch}/a\\
 \text{degrees, restricted balances and }|\widehat U_C|\text{ divided by }a&C_{\rm ch}u_{\rm ch}/a\\
 \text{loss in the large-cut coefficient}&C_{\rm ch}u_{\rm ch}/a
\end{array}
\label{eq:completion:marked-comparison-summary}
\end{equation}
Neighborhood counts over $A$ and $B$ are divided by $a$ and $|B|$,
respectively, and their roots include vertex roots in $X\setminus A$ and hub
roots in $Y\setminus B$. The weighted sums in the first row already include their
normalizations. On a local tuple, every indicator in the loads, counts and
neighborhood counts is of an arc or spoke with an auxiliary endpoint in $A\cup B$.
So their bounds also hold with $u_{\rm ch}$ replaced by
$\Delta_*(\operatorname{star}(\mathcal Q\triangle\widetilde{\mathcal Q};A\cup B))$,
by the same derivations.

\paragraph{Changes in loads and cycle and path counts.}
For $\widehat Z^A_{v,u,j}$, $|\mathcal C^A(u)|$ and
$|\mathcal F_j^A(v,v';u)|$, we apply
Lemma~\ref{lem:completion:marked-estimate-changes} to
$\mathcal Q[A\cup Y],\widetilde{\mathcal Q}[A\cup Y]$, with the functions
$\omega_{A,u}$ and with $u_{\rm ch}$ playing the role of $t$.
For $\widehat L_e$, $|\mathcal C(u,u')|$ and
$|\mathcal F_j(v,v';u,u')|$, we apply
Lemma~\ref{lem:completion:marked-wheel-changes} to
$\mathcal Q[A\cup B],\widetilde{\mathcal Q}[A\cup B]$, with $A$, $B$, $P[A]$,
$\pi|_A$, $3d$ and $u_{\rm ch}$ playing the roles of $V$, $U$, $P$, $\pi$, $b$
and $t$, and with the weighting $w_0$. Their hypotheses on the arcs and spokes hold
as both graphs are marked completion hosts and $\pi(A)=A$.
Lemmas~\ref{lem:completion:marked-estimate-changes} and~\ref{lem:completion:marked-wheel-changes} bound each load change by a constant multiple of
$u_{\rm ch}/a$, and the cycle and path count changes by constant multiples of
$u_{\rm ch}a^{c-1}$ and $u_{\rm ch}a^{c-2}$,
respectively. Dividing by $a^c$ and $a^{c-1}$ gives the second
and third rows of \eqref{eq:completion:marked-comparison-summary}.

\paragraph{Neighborhood counts and $|\widehat U_C|$.}
The neighborhood counts in
\eqref{eq:completion:marked-spoke-intersections} and
\eqref{eq:completion:marked-row-patterns} are the sizes of intersections of at
most three sets of the form $A\cap N_{R^j}^{\pm}(x)$ or
$A\cap N_{H^j}(u)$.
Each such set changes by a symmetric difference of size at most
$u_{\rm ch}$. Lemma~\ref{lem:pr:rt1-stability} therefore bounds
the change in each intersection size by $3u_{\rm ch}$.
For the hub counts $|B\cap N_{H^0}(S_0)\cap N_{H^K}(S_K)|$,
the same argument applied to the sets $B\cap N_{H^j}(x)$,
$x\in S_j$, gives $(|S_0|+|S_K|)u_{\rm ch}\le3u_{\rm ch}$.
The potential rim digraphs $\overline R^0,\overline R^K$, determined
by $P,\pi,d$, and the density parameters $p,p_K,s,t$ remain fixed.
Hence the two evaluations use the same neighborhood targets.
The normalized changes are at most $3u_{\rm ch}/a$ and
$3u_{\rm ch}/|B|\le6u_{\rm ch}/(\kappa a)$, respectively.

A hub can enter or leave $\widehat U_C$
only if a required spoke at some $v\in V(C)$ changes.
A vertex can enter or leave the intersection $N_{R^0}^+(x;A)\cap N_{R^0}^-(y;A)$
only if its membership in one of the two unmarked rim neighborhoods changes.
Thus, for distinct $x,y\in V$,
\begin{equation}
\begin{aligned}
 &\bigl||\widehat U_C(\widetilde{\mathcal Q})|-|\widehat U_C(\mathcal Q)|\bigr|\le\sum_{v\in V(C)}d_{\rm aux}(v;\mathcal Q\triangle\widetilde{\mathcal Q})\le cu_{\rm ch},\\
 &\bigl||A\cap N^+_{\widetilde R^0}(x)\cap N^-_{\widetilde R^0}(y)|-|A\cap N^+_{R^0}(x)\cap N^-_{R^0}(y)|\bigr|\le2u_{\rm ch}.
\end{aligned}
\label{eq:completion:marked-hub-change}
\end{equation}

\paragraph{Degrees and restricted balances.}
For $A_0\subseteq V$, $B_0\subseteq U$, $v\in V$, $u\in U$ and
$j\in\{0,K\}$, each of
\begin{equation*}
 |d^\pm_{\widetilde R^j}(v;A_0)-d^\pm_{R^j}(v;A_0)|,\quad
 |d_{\widetilde H^j}(v;B_0)-d_{H^j}(v;B_0)|,\quad
 |d_{\widetilde H^j}(u;A_0)-d_{H^j}(u;A_0)|
\end{equation*}
is at most $u_{\rm ch}$.
Writing $R:=R^0\mathbin{\dot\cup} R^K$ and $H:=H^0\mathbin{\dot\cup} H^K$, recall
that the restricted balances in \eqref{eq:completion:marked-differences} are
\begin{equation*}
\begin{aligned}
 a_{\mathcal Q}^{\pm,A_0,B_0}(v)&=d_R^\pm(v;A_0)-d_H(v;B_0),\qquad
 a_{\mathcal Q}^{K,A_0,B_0}(v)=d_{R^K}^-(v;A_0)-d_{H^K}(v;B_0),\\
 a_{\mathcal Q}^{{\rm hub},A_0}(u)&=d_{H^0}(u;A_0)-(c-1)d_{H^K}(u;A_0).
\end{aligned}
\end{equation*}
Consequently,
\begin{equation*}
|a_{\widetilde{\mathcal Q}}^{\ell,A_0,B_0}(v) -a_{\mathcal Q}^{\ell,A_0,B_0}(v)|\le cu_{\rm ch}
\quad(\ell\in\{+,-,K\}),\qquad |a_{\widetilde{\mathcal Q}}^{{\rm hub},A_0}(u) -a_{\mathcal Q}^{{\rm hub},A_0}(u)|\le cu_{\rm ch}.
\end{equation*}

\paragraph{Large cuts.}
Let $G_{\rm cut},\widetilde G_{\rm cut}$ be corresponding cut graphs:
either $H^j[A,B],\widetilde H^j[A,B]$, or the bipartite
representations of $R^j[A],\widetilde R^j[A]$, for $j\in\{0,K\}$.
Denote their common parts by $A_1,A_2$.
The parts are $(A,B)$ or $(A_{\rm out},A_{\rm in})$, so
$\min\{|A_1|,|A_2|\}\ge\kappa a/2$.
The graph with edge set $F_{\rm cut}:=E(G_{\rm cut})\setminus E(\widetilde G_{\rm cut})$
has maximum degree at most $u_{\rm ch}$, and
$G_{\rm cut}-F_{\rm cut}\subseteq\widetilde G_{\rm cut}$.
Let $0\le\delta<1/4$ and $h>0$, and suppose that $G_{\rm cut}$ satisfies the
$(\delta,h)$ large-cut condition and $h':=h-u_{\rm ch}/\min\{|A_1|,|A_2|\}>0$.
Lemma~\ref{lem:pr:cut-stability}, with $G_{\rm cut}$, $F_{\rm cut}$ and $u_{\rm ch}$
playing the roles of $J$, $F$ and $b$, shows that $G_{\rm cut}-F_{\rm cut}$, and hence
$\widetilde G_{\rm cut}$, satisfies the $(\delta,h')$ large-cut condition.
Thus the cut coefficient decreases by at most $2u_{\rm ch}/(\kappa a)$ whenever
$h'>0$, with the same $\delta$ and the same parts.

Let $C_{\rm loc}$ be the constant $C_{\rm stab}$ of
Lemma~\ref{lem:completion:marked-estimate-changes} for $c$ and $B_\omega$.
Let $C_{\rm pack}$ be the constant $C_{\rm stab}$ of
Lemma~\ref{lem:completion:marked-wheel-changes} for $c$ and $B_\omega$.
A common choice for all the bounds in
\eqref{eq:completion:marked-comparison-summary} is
\begin{equation}
 C_{\rm ch}(c,\kappa,B_{\omega})
  :=\max\{c,6/\kappa,C_{\rm loc},C_{\rm pack}\}.
 \label{eq:completion:marked-change-constant}
\end{equation}
Here $C_{\rm loc}$ and $C_{\rm pack}$ bound the changes of the loads and of the cycle and path counts, and
$c$ and $6/\kappa$ cover the remaining bounds derived above.

\subsection{The packing}
\label{subsec:completion:marked-packing}
\begin{proof}[Proof of Lemma~\ref{lem:completion:marked-cover-down}]
\startlocalclaims
Let $c\ge c_0$, and fix the weightings of
Lemmas~\ref{lem:completion:marked-near:local}
and~\ref{lem:completion:marked-near:packing}. With probability at least $1-N^{-1/2}$,
the conclusions of Lemmas~\ref{lem:completion:marked-near:balance}--\ref{lem:completion:marked-near:packing} hold. Fix such an outcome, and let $\mathcal R$ be
as in the lemma.
Claim~\ref{clm:protected:inner:marked} uses the balances at the vertices and hubs of
$(I,J)$ and the cuts on $(I,J)$, Claim~\ref{clm:protected:deep:marked} uses
Lemmas~\ref{lem:completion:marked-near:nbhd} and~\ref{lem:completion:marked-near:local} on $(V,U;V,U)$, and Claim~\ref{clm:protected:active:marked} uses
Lemma~\ref{lem:completion:marked-near:packing}, the balances, the cuts on $(V',U')$,
Lemmas~\ref{lem:completion:marked-near:nbhd} and~\ref{lem:completion:marked-near:local} on $(I',J';V',U')$ and the spoke
estimates of Lemma~\ref{lem:completion:marked-near:nbhd} on $(V,U;V,U)$.

Here $\alpha<1/20$, $p_{\rm rim}<1/2$ and $p\ge p_{\rm rim}$, and
$c\ge\max\{8,c_{\rm cap}\}$ by the choice of $c_0$. Moreover,
$\omega_{\rm est}\le s_*/(c-1)\le s/(c-1)$, and $\pi$ has no
fixed points, as $L_\pi>10d$. Since $\omega_{\rm est}\le\varrho_*/8$,
$10\alpha\le\alpha_0/2$ and $\delta\le\varepsilon_*/4$, the bounds
\eqref{eq:protected:geometry:marked} give $\omega_{\rm est}N\le M\le N$ and
$\omega_{\rm est}m\le|J|\le m$, and the estimates
\eqref{eq:family:protected-profiles:marked} hold with $\varepsilon_*N/4$,
$\varepsilon_*m/4$ and $1/2+10\alpha$ in place of $\delta N$, $\delta m$ and
$1/2+\alpha_0/2$.
We use \eqref{eq:protected:geometry:marked} and
\eqref{eq:family:protected-profiles:marked} in this form.
The following constants depend only on $c,\alpha,p_{\rm rim},\varrho_*,s_*$
and $\omega_{\rm est}$. Let $t_*:=s_*/(c-1)$.
Let $\beta_*$ be given by Lemma~\ref{lem:completion:marked-local-extensions} with
$\omega_{\rm est}$ playing the role of $\varrho_*$ and with the same $s_*$, and set
$\beta_0:=\min\{\omega_{\rm est}\beta_*,t_*^2\omega_{\rm est}/8\}$.
Let $E_{\rm hub}$ be the constant $\eta_*$ of
Lemma~\ref{lem:completion:marked-hub-factor} with $\omega_{\rm est}/4$ and
$\omega_{\rm est}^{-1}$ playing the roles of $\beta$ and $B_\omega$.
Let $K_{\rm end}$ and $e_0$ be the constants $C$ and $e_0$ given by
Lemma~\ref{lem:new:marked-endpoint-counts} when $\omega_{\rm est}/2$ and
$\varrho_*t_*/2$ play the roles of $\kappa$ and $p_*$, and let
$c_{\rm end}$ be the minimum of $1$ and its constant $a_0$.
Set $\lambda_{\rm pair}:=t_*c_{\rm end}/64$ and
$\epsilon_{\rm pair}:=\lambda_{\rm pair}/16$.
Let $\eta_{\rm end}$ and $\zeta_{\rm end}$ be the constants $\eta_0$ and $\zeta$ of
Theorem~\ref{thm:new:fresh-candidacy} with $t_*$, $c_{\rm end}$ and
$\epsilon_{\rm pair}$ playing the roles of $p_*$, $a$ and $\epsilon$, and set
$E_{\rm end}:=\min\{\eta_{\rm end},e_0,t_*/2,t_*^2\epsilon_{\rm pair}c_{\rm end}/24\}$.
Let $C_{\rm ch}$ be the constant of Section~\ref{subsec:completion:marked-comparisons},
given in \eqref{eq:completion:marked-change-constant}, with $\omega_{\rm est}$ and $\omega_{\rm est}^{-1}$ playing the roles of $\kappa$ and
$B_\omega$. Its size and coefficient bounds and its invariance condition hold for the local tuple $(V,U;V,U)$ in
Claim~\ref{clm:protected:deep:marked} and for the packing pair $(V',U')$ and the local
tuple $(I',J';V',U')$ in Claim~\ref{clm:protected:active:marked}, by
$\pi(I)=I$, $\pi(T)=T$, \eqref{eq:protected:geometry:marked}, Lemma~\ref{lem:completion:marked-near:local},
\eqref{eq:protected:marked-weight-data} and the size bounds at the start of the proof of
Claim~\ref{clm:protected:active:marked}.
Let $\varepsilon_{\rm rim}$, $\varepsilon_{\rm load}$ and $\varepsilon_{\rm sp}$ be the
error bounds of Lemma~\ref{lem:new:relative-marked-packing} for the rim degrees, the
loads and the spoke estimates, with $\alpha/4$, $\omega_{\rm est}/2$ and
$\omega_{\rm est}^{-1}$ playing the roles of $\alpha$, $\omega_U$ and $B_\omega$, and with
$\omega_{\rm est}$ playing the roles of $p_*,\beta,\delta_{\rm cut}'$ and $h_{\rm cut}'$, and set
$\varepsilon_0:=\min\{\varepsilon_{\rm rim},\varepsilon_{\rm load},\varepsilon_{\rm sp}\}/2$.
Set $c_{\rm fac}:=\omega_{\rm est}/2$. Let $a_{\rm f}$ be the constant called $a$ in
Lemma~\ref{lem:local:marked-hub-absorbers} with $c_{\rm fac}$ playing the role of $\beta$, and
let $\eta_{\rm fr}^{\rm mark}$ and $\zeta_{\rm fac}$ be the constants $\eta_0$ and $\zeta$ of
Lemma~\ref{lem:new:bernoulli-factor} with $a_{\rm f}$, $c!$ and
$\omega_{\rm est}^{-1}c_{\rm fac}^{1-c}$ playing the roles of $a$, $J$ and $B$.
The proof of Claim~\ref{clm:protected:deep:marked} defines constants $C_0,C_E,C_D$ that
also depend only on these parameters. We choose new constants $\xi$, $\eta$,
$\zeta_*$, $t_0$, $\varepsilon_1$ and $C_{\rm cov}$ such that
\begin{equation*}
\delta_{\rm bal}\ll\xi\ll\sigma\ll\eta_{\rm bal}\ll\eta\ll\gamma\ll\epsilon
\ll\varepsilon_*\ll\zeta_*\ll t_0\ll\varepsilon_1,1/C_{\rm cov}
\ll\alpha,p_{\rm rim},\varrho_*,s_*,\omega_{\rm est},1/c,
\end{equation*}
as \eqref{eq:completion:marked-near-hierarchy} allows, and as $1/N\ll1/d,\delta$ we
may take $N$ sufficiently large in terms of $d$ and these constants.

Claim~\ref{clm:protected:inner:marked} chooses a sparse subgraph $D$ of
$\mathcal R[I\cup J]$ with $D[T\cup W]=\varnothing$ such that
$\mathcal R[I\cup J]-D$ is marked $c$-wheel-divisible. The arcs and spokes of
$\mathcal R[I\cup J]-D$ at $T\cup W$ remain, so the other arcs and spokes of
$\mathcal R$ at $T\cup W$ have the degrees of a divisible graph there. In this proof, the vertices of a marked wheel are its auxiliary rim vertices and its hub.
Claim~\ref{clm:protected:deep:marked} first extends each arc and spoke of $D$
with an auxiliary endpoint in $T\cup W$ to a wheel whose other vertices lie
outside $I\cup J$. It covers the remaining arcs and spokes from $T\cup W$ to the
outside of $I\cup J$ by wheels with just one vertex in $I\cup J$. Thus the arcs and spokes that these two packings use inside $I\cup J$ are precisely those of $D$
with an auxiliary endpoint in $T\cup W$, and they have $\Delta_*$ at most
$\sigma|I|$. Claim~\ref{clm:protected:active:marked} covers the remaining arcs and
spokes with an auxiliary endpoint outside $I\cup J$, and
Claim~\ref{clm:protected:restore:marked} checks the conclusions.

The proof of Claim~\ref{clm:protected:active:marked} uses four further
parameters, each defined where it first appears. The reservoirs of its
Step~1 retain each arc and spoke of $\mathcal Q'$ with exactly one auxiliary
endpoint in $I'\cup J'$ independently with probability $\tau=\gamma^4$, where
$\mathcal Q'$ is the graph defined before the claim. In Step~2,
the approximate packing is found in the graph $\mathcal Q^-$ defined there, which contains neither the reservoirs nor the arcs and spokes inside $I'\cup J'$. It leaves uncovered a subgraph of $\mathcal Q^-$ with $\Delta_*$ at most
$\gamma_0n'$, where $\gamma_0=\gamma^{36}$, and the wheels that cover the arcs
and spokes of this subgraph with both auxiliary endpoints outside $I\cup J$ have
a union with $\Delta_*$ at most $\gamma_{\rm cov}n'$, where
$\gamma_{\rm cov}=\gamma^{12}$. The packing of the claim uses a graph with
$\Delta_*$ at most $\nu N$ inside $I'\cup J'$, where $\nu=\gamma\epsilon/200$.
Together with the bound $C_{\rm cov}\xi m$ on $\Delta_*(D)$ from
Claim~\ref{clm:protected:inner:marked}, this gives the bound $\gamma m$ in
\eqref{eq:family:protected-output:marked}.

Let $\mathfrak C:=\mathcal R[I\cup J]$.
\begin{localclaim}\label{clm:protected:inner:marked}
There is a typed extended subgraph
$D\subseteq\mathfrak C$ with $D[T\cup W]=\varnothing$ and
$\Delta_*(D)\le C_{\rm cov}\xi m$ such that $\mathfrak C-D$ is marked $c$-wheel-divisible.
\end{localclaim}
\begin{proof}
Let $R_{\mathfrak C}^j,H_{\mathfrak C}^j$ be the type-$j$ rim and spoke graphs of
$\mathfrak C$, for $j\in\{0,K\}$. The forbidden subgraphs for
Lemma~\ref{lem:four:typed-correction} are
$F_{R,j}\subseteq D_{R_{\mathfrak C}^j}$ and
$F_{H,j}\subseteq H_{\mathfrak C}^j$, defined by
$E(F_{R,j}):=\beta_{R_{\mathfrak C}^j}\bigl(E(R_{\mathfrak C}^j[T])\bigr)$ and $F_{H,j}:=H_{\mathfrak C}^j[T,W]$.
Here $\beta_{R_{\mathfrak C}^j}$ sends each arc $x\to y$ to its indexed edge $x_{\rm out}y_{\rm in}$ in the bipartite representation of $R_{\mathfrak C}^j$, as in~\eqref{eq:digraph:bipartite-representation}.
We apply Lemma~\ref{lem:four:typed-correction} with $m$, $I$, $J$ and
$\delta_{\rm bal}$ playing the roles of $n$, $V$, $U$ and $\eta$, with
$\omega_{\rm est}$ playing the roles of $\omega$, $h$ and $\delta_0$, and with the same
$c,\xi$. The resulting deletion avoids
$R_{\mathfrak C}^j[T]$ and $H_{\mathfrak C}^j[T,W]$ for both types,
so $D[T\cup W]=\varnothing$.
The ratio $\omega_{\rm est}m\le|J|\le m$ follows from
\eqref{eq:protected:geometry:marked} and $\omega_{\rm est}\le\varrho_*/8$.
For each $j\in\{0,K\}$, the bipartite graphs
$D_{R_{\mathfrak C}^j}$ on $(I_{\rm out},I_{\rm in})$ and $H_{\mathfrak C}^j$ on
$(I,J)$ have cut parameters
$(\omega_{\rm est},2\omega_{\rm est})$ by
\eqref{eq:protected:marked-cut-data}.
The forbidden subgraphs satisfy
$\Delta(F_{R,j}),\Delta(F_{H,j})\le |T|+|W|\le2\epsilon m$,
and each part has size at least $\omega_{\rm est}m$.
Lemma~\ref{lem:pr:cut-stability}, with $\omega_{\rm est}$, $2\omega_{\rm est}$ and
$2\epsilon m$ playing the roles of $\delta$, $h$ and $b$, therefore gives cut
coefficient at least
$2\omega_{\rm est}-\frac{2\epsilon}{\omega_{\rm est}} \ge\omega_{\rm est}$ on $D_{R_{\mathfrak C}^j}-F_{R,j}$
and $H_{\mathfrak C}^j-F_{H,j}$. Thus these graphs satisfy the required
$(\omega_{\rm est},\omega_{\rm est})$ large-cut condition,
since $2\epsilon\le\omega_{\rm est}^2$.
The second line of \eqref{eq:protected:marked-reference-errors} gives
$\|\mathbf a_{\mathcal R}^{I,J}\|_{I,J}\le\delta_{\rm bal}m$.
Lemma~\ref{lem:four:typed-correction} gives $\Delta_{\rm aux}(D)\le100c\xi m$.
By \eqref{eq:physical:degree-comparison},
$\Delta_{\rm phys}(D)\le200c\xi m$, so $\Delta_*(D)\le C_{\rm cov}\xi m$.
\end{proof}
Fix $D$ from Claim~\ref{clm:protected:inner:marked}.
Define $\mathcal K$ and the set $E_{\rm del}$ by
\begin{equation*}
 E(\mathcal K):=\operatorname{star}(E(\mathfrak C-D);T\cup W),\qquad
 E_{\rm del}:=\operatorname{star}(E(D);T\cup W),
\end{equation*}
and let $\mathcal Q:=\mathcal R-\mathcal K$.
Since $\mathcal K$ contains every arc and spoke of $\mathfrak C-D$
with an auxiliary endpoint in $T\cup W$, its degrees at these vertices satisfy,
for each $j\in\{0,K\}$,
\begin{equation*}
 d_{R_{\mathcal K}^j}^{\pm}(v)=d_{R_{\mathfrak C-D}^j}^{\pm}(v),\quad
 d_{H_{\mathcal K}^j}(v)=d_{H_{\mathfrak C-D}^j}(v)\quad(v\in T),\qquad
 d_{H_{\mathcal K}^j}(u)=d_{H_{\mathfrak C-D}^j}(u)\quad(u\in W).
\end{equation*}
Here, $R_{\mathcal K}^j,H_{\mathcal K}^j$ are the type-$j$ rim and
spoke graphs of $\mathcal K$, and $R_{\mathfrak C-D}^j,H_{\mathfrak C-D}^j$
are those of $\mathfrak C-D$.
Since $\pi(T)=T$, a rim arc is incident with
$T$ if and only if its physical image is incident with $T$. Moreover, $\operatorname{star}(E(\mathcal Q[I\cup J]);T\cup W)=E_{\rm del}$
and $\Delta_*(E_{\rm del})\le C_{\rm cov}\xi m\le\xi N$. The identity follows from $\mathcal R[I\cup J]=\mathfrak C$,
and the bound from $\Delta_*(D)\le C_{\rm cov}\xi m$, $m\le\epsilon N$ and $C_{\rm cov}\epsilon\le1$.

Let $X:=V\setminus I$ and $Z:=U\setminus J$. In the rest of this proof, $X$
denotes this set and not the set of vertex roots of a local tuple, and every
local tuple is written out explicitly.
Among the edges of $\mathfrak C$ incident with $T\cup W$, those in
$E_{\rm del}$ will be covered and those in $\mathcal K$ will remain.
The subsequent packings lie in $\mathcal Q=\mathcal R-\mathcal K$,
and the final remainder is obtained from $\mathcal R$ by removing
only their wheels.
\begin{localclaim}\label{clm:protected:deep:marked}
There are physical-edge-disjoint marked $c$-wheel packings $\mathcal P_E,\mathcal P_D$
in $\mathcal Q$ such that, writing
$F_E:=\bigcup_{W(C,u)\in\mathcal P_E}W(C,u)$ and
$F_D:=\bigcup_{W(C,u)\in\mathcal P_D}W(C,u)$, we have
\begin{equation*}
 E(F_E)\cap E(\mathcal Q[I\cup J])=E_{\rm del},\qquad
 |E(W(C,u))\cap E_{\rm del}|=1\quad(W(C,u)\in\mathcal P_E),\qquad
 \Delta_*(F_E)\le C_E\sqrt\xi N.
\end{equation*}
We write $\mathcal Q_0:=\mathcal Q-F_E$, with type-$j$ spoke graphs
$H^j_{\mathcal Q_0}$ for $j\in\{0,K\}$. Then
\begin{equation}
\begin{gathered}
 \operatorname{star}(E(\mathcal Q_0);T\cup W)\subseteq E(F_D),\quad
 \operatorname{star}(E(F_D);(I\setminus T)\cup(J\setminus W))=\varnothing,\\
 \max_{z\in X\cup Z}\max\{d_{\rm aux}(z;F_D),d_{\rm phys}(z;F_D)\}
 \le C_D(|T|+|W|).
\end{gathered}
\label{eq:completion:deep-output:marked}
\end{equation}
Every wheel of $\mathcal P_D$ has exactly one vertex in $T\cup W$, and its
other vertices lie in $X\cup Z$. Here, the vertices of a marked wheel are its
auxiliary rim vertices and its hub.
\end{localclaim}
\begin{proof}
We use the extension sets $N_j(v,u;A)$, $N_{00}(v,w,u;A)$ and $N_{0K}(v,w,u;A)$ of
Section~\ref{sec:common:inner-extensions}, each evaluated in a specified typed graph.
The first line of \eqref{eq:completion:marked-row-patterns},
with $(\tau,e,j)=(0,+,0),(K,+,K)$ and $J_j=\{u\}$, gives the
lower bounds on $|N_0(v,u;V)|$ and $|N_K(v,u;V)|$ in \eqref{eq:extensions:marked-vertex-input}
for $\mathcal R$ on $(V,U)$. Its next two lines count $N_{00}$ and $N_{0K}$, respectively,
with $V$, $N$ and $\varepsilon_*$ playing the roles of $A$, $a$ and $\varepsilon$, for every $v,w\in V$ and $u\in U$, subject
to $v\ne w$ for $N_{00}$ and $v\ne\pi(w)$ for $N_{0K}$.
Equation~\eqref{eq:completion:marked-hub-intersections} gives
\eqref{eq:extensions:marked-index-input} with
$U$, $|U|$ and $\varepsilon_*$ playing the roles of $B$, $b$ and $\varepsilon$, for all disjoint
$S_0,S_K\subseteq V$ whose union is $(3d,\pi)$-separated and has
size at most three. The degree bound on $P$ gives the remaining
neighborhood hypothesis.
We apply Lemma~\ref{lem:completion:marked-local-extensions}, with the parameters
fixed for $\beta_*$, on $(V,U)$. Since $|U|\ge\omega_{\rm est}N$ and
$\beta_0\le\omega_{\rm est}\beta_*$, each
extension set and each permitted common hub neighborhood has at least
$\beta_0N$ elements.
Set $C_0:=80c/\beta_0$, $C_E:=3c$ and $C_D:=3c+3(C_0+1)$.
\paragraph{Covering the edges of $E_{\rm del}$.}
We construct a marked $c$-wheel for each $e\in E_{\rm del}$, successively
and with disjoint physical edge sets. The extension sets used for these
wheels are evaluated in $\mathcal R$. For a rim arc
$e=(x\to y,j)$, its hub $u\in U\setminus J$ satisfies
$xu\in H^0_{\mathcal R}$ and $yu\in H^j_{\mathcal R}$.
The auxiliary endpoints have $\pi$-distance greater than $3d$,
so Lemma~\ref{lem:completion:marked-local-extensions}\textup{\ref{item:extensions:marked-index}}
gives at least $\beta_0N$ candidate hubs before exclusions.
The remaining rim arcs form a directed path of length $c-1$
from $y$ to $x$. Its first new vertex lies in $N_K(y,u;V)$
if $j=0$, and in $N_0(y,u;V)$ if $j=K$.
Subsequent single-arc extensions use $N_0(v,u;V)$ at the current
last vertex $v$, and the final new vertex lies in $N_{00}(v,x,u;V)$.

For a prescribed unmarked spoke $xu$, the first new vertex lies
in $N_K(x,u;V)$, subsequent single-arc extensions use $N_0$,
and the final two arcs are supplied by $N_{00}(v,x,u;V)$.
For a prescribed marked spoke $xu$, all single-arc extensions
use $N_0$, starting with $N_0(x,u;V)$, and the final two arcs
are supplied by $N_{0K}(v,x,u;V)$. In this case $x$ is the head
of the unique marked arc. Each spoke construction produces
a directed cycle of length $c$.
Every additional rim vertex lies outside $I$ and has $\pi$-distance
greater than $3d$ from the rim vertices already chosen in the
current wheel. In particular, $v\ne\pi(x)$ for the final
$N_{0K}$ extension. Since $c\ge8$, the first arc of a completing
path and its final two arcs occupy distinct positions.

There are at most $\xi N^2$ prescribed edges. During this
construction, let $f_E(v)$ count the previous free choices of $v$
as an auxiliary rim vertex, and let $g_E(u)$ count the
wheels whose hub was freely chosen to be $u$. Let
$L_E(v):=f_E(v)+f_E(\pi^{-1}(v))$.
We may choose $v$ freely as an auxiliary rim vertex only while
$L_E(v),L_E(\pi(v))<\sqrt\xi N$, and $u$ freely as a hub only while
$g_E(u)<\sqrt\xi N$.
Each wheel has at most $c$ free choices of auxiliary rim vertices and one free choice of a hub, so
$\sum_vL_E(v)\le2c\xi N^2$ and $\sum_ug_E(u)\le\xi N^2$. Hence at most $4c\sqrt\xi N$ rim
vertices and $\sqrt\xi N$ hubs are excluded by these limits.
At a hub $u$, the wheels for its prescribed spokes and its free choices give
degree at most $c(\xi N+\lceil\sqrt\xi N\rceil)$. At a rim vertex $w$, the wheels
for prescribed arcs and spokes with an auxiliary endpoint in $\{w,\pi^{-1}(w)\}$ and the
free choices counted by $L_E(w)$ give at most $3(2\xi N+\lceil\sqrt\xi N\rceil)$
to either degree. Since $\xi\le1$ and $\sqrt\xi N\ge1$, every partial union has
$\Delta_*\le3c\sqrt\xi N=C_E\sqrt\xi N$.

At the fixed endpoints or hub of an extension, previously used
physical edges therefore exclude $O_c(\sqrt\xi N)$ candidates.
Together with the at most $\epsilon N$ candidates in $I$ or $J$, the vertices and
hubs at their limits and the $O_c(d)$ candidates within $\pi$-distance $3d$ of the
rim vertices of the current wheel, fewer than $\beta_0N/2$ candidates are
excluded.
Every wheel meets $\mathcal Q[I\cup J]$ exactly
in its prescribed edge, so no later edge of $E_{\rm del}$ is used.
This gives $\mathcal P_E$ and $F_E$, both empty when $E_{\rm del}=\varnothing$.

\paragraph{Covering the edges incident with $T\cup W$.}

Recall that $\mathcal Q_0=\mathcal R-\mathcal K-F_E$, and let
$h:=|T|+|W|\le2\epsilon m\le2\epsilon^2N$. Also $|I|+|J|\le2\epsilon N$.
Since $\operatorname{star}(E(\mathcal Q[I\cup J]);T\cup W)=E_{\rm del}$ and
$E(F_E)\cap E(\mathcal Q[I\cup J])=E_{\rm del}$, all edges of
$\mathcal Q_0$ at $T\cup W$ go to $X\cup Z$.
At $v\in T$, the three differences $a^+_{\mathcal Q_0}(v),a^-_{\mathcal Q_0}(v),a^K_{\mathcal Q_0}(v)$
vanish, and $a^{\rm hub}_{\mathcal Q_0}(u)=0$ for $u\in W$: the graph $\mathcal R$
is divisible, $\mathcal K$ has the same degrees there as
the divisible graph $\mathfrak C-D$, and $F_E$ is a union of wheels.

Let $\ell_{\rm free}(v)$ be the number of previous choices of
$v\in X$ as a new internal path vertex in this construction,
and set $\ell_{\rm use}(v):=\ell_{\rm free}(v)+\ell_{\rm free}(\pi^{-1}(v))$.
Each previous choice of $v\in X$ contributes once to
$\ell_{\rm use}(v)$ and once to $\ell_{\rm use}(\pi(v))$.
Each new internal path vertex is chosen from
$\{v\in X:\ell_{\rm use}(v)<C_0h \text{ and }\ell_{\rm use}(\pi(v))<C_0h\}$. We construct the packing
successively, maintaining
\begin{equation}
 \max_{z\in X\cup Z}
 \max\{d_{\rm aux}(z;F_{\rm old}),d_{\rm phys}(z;F_{\rm old})\}
 \le C_Dh,
 \label{eq:cleanup:partial-degree:marked}
\end{equation}
where $F_{\rm old}$ is the union of the wheels chosen so far for $\mathcal P_D$.
The bound \eqref{eq:cleanup:partial-degree:marked} holds for the empty packing.
Suppose it holds for the union $F_{\rm old}$ of the wheels already chosen. The
unused graph is $\mathcal Q_0-F_{\rm old}$. At the start of each new root, we
evaluate the local estimates in
$\mathcal Q_{\rm ep}:=\mathcal Q_0-(F_{\rm old}[X\cup Z])$,
which removes only the edges of $F_{\rm old}$ whose auxiliary
endpoints both lie in $X\cup Z$.
The additional typed edges of $\mathcal Q_{\rm ep}$, compared with
$\mathcal Q_0-F_{\rm old}$, have an auxiliary endpoint at a previously
processed root in $T\cup W$. Each wheel constructed below uses only
its current root and vertices of $X\cup Z$, so it avoids these edges.
Distinct rim arcs of $\mathcal R$ have distinct physical images, as $\mathcal R$ is
physically injective, and each spoke of $\mathcal R$ has only one type, as
$E(H^0_{\mathcal R})\cap E(H^K_{\mathcal R})=\varnothing$. So no typed edge of the
wheel has the same physical image as a used edge.
Since $\pi(X)=X$, the inductive bound gives
$\Delta_*(F_{\rm old}[X\cup Z])\le C_Dh$, and $\Delta_*(\mathcal K)\le2|I|+|J|\le3\epsilon N$,
since $\pi(I)=I$, $\mathcal R$ is physically injective and each spoke has only one type.
Hence
\begin{equation*}
 \Delta_*\bigl((\mathcal Q_0-(F_{\rm old}[X\cup Z]))
                 \triangle\mathcal R\bigr)
 \le C_{\rm cov}\epsilon N+C_E\sqrt\xi\,N+C_Dh.
\end{equation*}
By the comparison bounds on $(V,U;V,U)$ with the fixed functions
$\omega_V$, changing from $\mathcal R$ to $\mathcal Q_{\rm ep}$ changes
$\widehat Z^V_{v,u,j}$, $N^{-c}|\mathcal C^V(u)|$ and
$N^{1-c}|\mathcal F_j^V(v,v';u)|$ by at most
$C_{\rm ch}C_{\rm cov}(\epsilon+\sqrt\xi+h/N)$ for all their permitted roots, as
$C_{\rm cov}\ge C_E,C_D$. The same bound controls the change in each
neighborhood count after division by $N$ for counts of rim vertices and
by $|U|$ for counts of hubs. Since $h\le2\epsilon^2N$,
the positive cycle and path lower bounds retain at least half
their original values.

We first verify the hypotheses for selecting a cycle factor at a hub, then those for the five endpoint assignment graphs $D_{x,i}$.
Set $\delta_P(V):=N^{-1}\max_{v\in V}|d_P(v)-2|U|/\varrho|$.
Let $e_{\rm rt}$ be the largest of the errors in
\eqref{eq:completion:marked-spoke-intersections} and
\eqref{eq:completion:marked-row-patterns}, divided by $N$,
and in \eqref{eq:completion:marked-hub-intersections}, divided
by $|U|$, all evaluated in $\mathcal Q_{\rm ep}$ on $(V,U;V,U)$.
Set
\begin{equation*}
 e_Z:=\max_{\substack{v\in V,\ u\in U\\j\in\{0,K\}}}
 \bigl|\widehat Z^V_{v,u,j}
              (\mathcal Q_0-(F_{\rm old}[X\cup Z]))-1\bigr|.
\end{equation*}
By Lemmas~\ref{lem:completion:marked-near:nbhd} and~\ref{lem:completion:marked-near:local} and the change bound, both $e_{\rm rt}$ and
$e_Z$ are at most $\varepsilon_*+C_{\rm ch}C_{\rm cov}(\epsilon+\sqrt\xi+2\epsilon^2)$.
So Lemma~\ref{lem:completion:marked-local-extensions} also applies to
$\mathcal Q_{\rm ep}$ with $e_{\rm rt}$ playing the role of $\varepsilon$, and its
extension sets have at least $\beta_0N$ elements for the root choices above.
For the endpoint estimates, denote the spoke graphs of
$\mathcal Q_{\rm ep}$ by $H_{\rm ep}^0,H_{\rm ep}^K$.
Recall the endpoint assignment graphs of
Definition~\ref{def:endpoints:assignment-graphs} for $\mathcal Q_{\rm ep}$
on $(V,U)$. Here $A_j(x)$ and $X_j(x)$ are its incoming and outgoing
type-$j$ arcs at $x$, respectively, and
$Y_j(x):=N_{H_{\rm ep}^j}(x)$. Their parts and required endpoint
spoke types are
\begin{equation*}
\begin{array}{c|c|c|c}
i&P_{x,i}&Q_{x,i}&\tau_i\\\hline
1&A_K(x)&Y_K(x)&0\\
2&A_0(x)&Y_0(x)&0\\
3&X_K(x)&Y_0(x)&K\\
4&X_0(x)&Y_0(x)&0\\
5&X_0(x)&Y_K(x)&0
\end{array}
\end{equation*}
The map $\ell_{x,i}$ sends an incoming arc $v\to x$ or an outgoing
arc $x\to v$ to $v$. Thus, for $a'\in P_{x,i}$ and
$u\in Q_{x,i}$,
$a'u\in E(D_{x,i})$ if and only if
$\ell_{x,i}(a')u\in E(H_{\rm ep}^{\tau_i})$.
The corresponding potential arc set is $\overline P_{x,i}$.
Set $\sigma_1:=\sigma_5:=K$ and $\sigma_2:=\sigma_3:=\sigma_4:=0$,
so $r_i=s_{\sigma_i}$ and $z_i=s_{\tau_i}$, where $s_0:=s$ and $s_K:=t$.
For $a',a''\in\overline P_{x,i}$, write
$v:=\ell_{x,i}(a')$ and $v':=\ell_{x,i}(a'')$. Then
\begin{equation}
\begin{aligned}
 Q_{x,i}&=U\cap N_{H_{\rm ep}^{\sigma_i}}(x),\\
 \mathcal N_{x,i}(a')
 &=U\cap N_{H_{\rm ep}^{\sigma_i}}(x)\cap N_{H_{\rm ep}^{\tau_i}}(v),\\
 \mathcal N_{x,i}(a')\cap\mathcal N_{x,i}(a'')
 &=U\cap N_{H_{\rm ep}^{\sigma_i}}(x)
       \cap N_{H_{\rm ep}^{\tau_i}}(\{v,v'\}),\\
 \ell_{x,i}(\mathcal M_{x,i}(u))
 &=\ell_{x,i}(P_{x,i})\cap N_{H_{\rm ep}^{\tau_i}}(u).
\end{aligned}
\label{eq:completion:marked-endpoint-identities}
\end{equation}
Set $q_1:=q_3:=p_K$, $q_2:=q_4:=q_5:=p$ and
$m_{x,i}:=|\overline P_{x,i}|$. Apply \eqref{eq:completion:marked-row-patterns} with the arc type and direction defining $P_{x,i}$ and with $j=\tau_i$. Taking $J_j=\varnothing$ gives $|P_{x,i}|=q_i m_{x,i}\pm e_{\rm rt}N$. Taking $J_j=\{u\}$ and using the injectivity of $\ell_{x,i}$ gives $|\mathcal M_{x,i}(u)|=z_iq_i m_{x,i}\pm e_{\rm rt}N$.
We apply \eqref{eq:completion:marked-hub-intersections} to
$\{x\}$, $\{x,v\}$ and $\{x,v,v'\}$ in the first three lines
of \eqref{eq:completion:marked-endpoint-identities}.
If $a''\notin\mathcal E_{x,i}(a')\cup\{a'\}$, then
$x,v,v'$ are $(3d,\pi)$-separated, so the triple satisfies
the hypothesis of the hub-intersection estimate. This proves
\eqref{eq:endpoints:marked-input} with
$V$, $U$, $N$, $|U|$ and $e_{\rm rt}$ playing the roles of $A$, $B$, $a$, $b$ and $\varepsilon$.
The bounds for $\mathcal N_{x,i}(a')$ hold for every
$a'\in\overline P_{x,i}$, and those for $\mathcal M_{x,i}(u)$
hold for every $u\in U$.
Lemma~\ref{lem:completion:marked-hub-factor} requires the sum of the cycle weights
through each spoke neighbor of the hub to differ from one by at most $E_{\rm hub}$.
Here $\delta_P(V)\le\varepsilon_*/4$ by \eqref{eq:family:protected-profiles:marked}.
By the hierarchy and the bounds on $e_{\rm rt}$ and $e_Z$,
\begin{equation}
 e_Z\le E_{\rm hub}/2,\qquad
 K_{\rm end}\bigl(e_{\rm rt}+\delta_P(V)+(d+1)/N\bigr)
       \le E_{\rm end}/2.
\label{eq:completion:marked-factor-budget}
\end{equation}
Here, $p,p_K,s,t\ge\varrho_*t_*/2$, as required by
Lemma~\ref{lem:new:marked-endpoint-counts}, and
$|\mathcal E_{x,i}(a')|\le6d+1$ for each $a'$, by~\eqref{eq:endpoints:exceptional-bound}.
We first cover the spokes at the hubs $u\in W$, one hub at a time.
At the step for $u$, let $\mathcal Q_u:=\mathcal Q_0-(F_{\rm old}[X\cup Z])$,
with type-$j$ rim and spoke graphs $R_u^j,H_u^j$. The wheels chosen at earlier
roots for $\mathcal P_D$ avoid $u$, so
\begin{equation*}
 N_{H_u^j}(u)=N_{H_{\mathcal Q_0}^j}(u)\subseteq X
 \quad(j\in\{0,K\}),\qquad
 |N_{H_u^0}(u)|=(c-1)|N_{H_u^K}(u)|.
\end{equation*}
The identity
$N_{H_u^0}(u)\cap\pi(N_{H_u^K}(u))=\varnothing$
is inherited from \eqref{eq:completion:successor-disjointness}, since
$\mathcal Q_u$ is a typed extended subgraph of $\mathcal Q_0$.
We apply Lemma~\ref{lem:completion:marked-hub-factor} to $\mathcal Q_u$, with $N$,
$U$, $u$ and $3d$ playing the roles of $n$, $U$, $w$ and $b$, and with the
restriction of the fixed weighting $\omega_V$ to its cycles at $u$.
The classes $Y=N_{H_u^K}(u)$ and $O=N_{H_u^0}(u)$ of the lemma satisfy
$|O|=(c-1)|Y|$ and $|Y|\ge|\mathcal C^V(u)|N^{1-c}\ge\omega_{\rm est}N/2$ in
$\mathcal Q_u$, since each cycle of $\mathcal C^V(u)$ has exactly one vertex in $Y$, its
marked head, and at most $N^{c-1}$ cycles share a marked head.
The lemma gives a marked cycle factor in
$R_u^0\cup R_u^K$ on $N_{H_u^0}(u)\cup N_{H_u^K}(u)$.
Its auxiliary cycles are vertex-disjoint, and by the last conclusion of the lemma
their physical rim edges form a graph of maximum degree at most two.
Adjoining the spokes at $u$ gives degree at most three at each
vertex of $X$ in either representation.
The wheels chosen at hubs in $W$ therefore contribute at most
$3|W|$ to either degree at any vertex of $X$.

We next cover the arcs and spokes at the vertices $x\in T$.
At the step for $x$, let $\mathcal Q_x:=\mathcal Q_0-(F_{\rm old}[X\cup Z])$,
with type-$j$ rim and spoke graphs $G_x^j,H_x^j$, and define
\begin{equation*}
 k_x:=d_{G_x^K}^-(x;X),\qquad l_x:=d_{G_x^K}^+(x;X),\qquad
 s_x:=d_{H_x^0}(x;Z)+d_{H_x^K}(x;Z).
\end{equation*}
These count the incoming marked arcs, outgoing marked arcs and total
spokes at $x$. The wheels chosen at earlier roots for $\mathcal P_D$ use only their
root and vertices of $X\cup Z$, so $\mathcal Q_x$ and $\mathcal Q_0-F_{\rm old}$
have the same typed edges incident with $x$.
We apply Lemma~\ref{lem:new:marked-endpoint-counts}, with the parameters fixed for
$K_{\rm end}$, to $\mathcal Q_x$, with $V$, $U$, $2|U|/\varrho$, $e_{\rm rt}$ and
$\delta_P(V)$ playing the roles of $A$, $B$, $D_A$, $\varepsilon$ and $\delta$. Here
$N/2\le2|U|/\varrho\le2N$ by \eqref{eq:family:protected-profiles:marked}.
For each endpoint assignment graph $D_{x,i}$ of $\mathcal Q_x$ at $x$,
the arcs in $P_{x,i}$ satisfy $\ell_{x,i}(P_{x,i})\subseteq X$,
and the hubs in the opposite part satisfy $Q_{x,i}\subseteq Z$.
Write $e_{\rm ep}$ for the error bound in the conclusion of Lemma~\ref{lem:new:marked-endpoint-counts}.
By~\eqref{eq:completion:marked-factor-budget}, $e_{\rm ep}\le E_{\rm end}/2\le e_0$. So each
part of every $D_{x,i}$ has size between $c_{\rm end}N$ and $N$, and the same lemma
gives $k_x+l_x\le3s_x/c\le3s_x/8<s_x/2$.

Since $z_i\ge t$ and $s_x\le N$,
every vertex of $D_{x,i}$ has degree at least $(t-e_{\rm ep})c_{\rm end}N\ge tc_{\rm end}N/2\ge2\lambda_{\rm pair}s_x$.
Since $s_x\ge|Q_{x,i}|\ge c_{\rm end}N$, Lemma~\ref{lem:new:cuts-from-codegrees}
bounds, for $S_1\subseteq P_{x,i}$ and $S_2\subseteq Q_{x,i}$ with
$|S_1|,|S_2|\ge\epsilon_{\rm pair}s_x$, the quantity
$\bigl(e_{D_{x,i}}(S_1,S_2)/(|S_1||S_2|)-z_i\bigr)^2$ by
$\frac{3e_{\rm ep}}{\epsilon_{\rm pair}c_{\rm end}}
 +\frac{6d+2}{\epsilon_{\rm pair}^2c_{\rm end}^2N}\le t^2/4$,
as $N$ is large.
Hence $e_{D_{x,i}}(S_1,S_2)\ge(t/2)|S_1||S_2|
\ge\lambda_{\rm pair}|S_1||S_2|$.
The incoming-arc, outgoing-arc and spoke index sets all have size
$s_x$, with $|A_K(x)|=|Y_K(x)|=k_x$ and $|X_K(x)|=l_x$.
Together with $k_x+l_x<s_x/2$, these verify the size hypotheses of Lemma~\ref{lem:four:typed-pairing}.
The maps $\ell_{x,i}$ play the roles of $\ell_A$ and $\ell_X$ in that lemma, and
send an incoming arc $(v\to x,j)$ or an outgoing arc $(x\to v,j)$ to $v$. Physical injectivity of
$\mathcal Q_x$ allows at most one arc of each form for each $j\in\{0,K\}$. Thus each
vertex is the image of at most two incoming arcs and at most two outgoing arcs,
giving the preimage bounds $|\ell_A^{-1}(v)|,|\ell_X^{-1}(v)|\le2$ required there.
We apply it with $s_x$, $3d$, $2$, $1/2$, $\lambda_{\rm pair}$ and $\epsilon_{\rm pair}$
playing the roles of $s$, $b$, $M$, $\kappa$, $\lambda$ and $\epsilon$,
as $s_x\ge c_{\rm end}N$ and $N$ is large.

Let $f_x,g_x$ be its bijections from the incoming and outgoing
arc index sets to $Y_0(x)\mathbin{\dot\cup} Y_K(x)$, respectively, with all
index sets evaluated in $\mathcal Q_x$ as in
Definition~\ref{def:endpoints:assignment-graphs}. They satisfy
$f_x(A_K(x))=Y_K(x)$ and $g_x(X_K(x))\subseteq Y_0(x)$.
For $u\in Y_0(x)\mathbin{\dot\cup} Y_K(x)$, write
$g_x^{-1}(u)=(x\to y,j_+)$ and $f_x^{-1}(u)=(w\to x,j_-)$.
The endpoint assignment gives $\operatorname{dist}_\pi(y,w)>3d$,
$yu\in E(H_x^{j_+})$ and $wu\in E(H_x^0)$.
The remaining rim arcs must form a directed path of length
$c-2$ from $y$ to $w$ in $X$. The two endpoint spokes are
$yu,wu$, and we reserve these spokes for every pair before
choosing any internal path vertex. The extension sets used for these
paths are evaluated in $\mathcal Q_x$.
The identities for $f_x,g_x$ imply that at most one of $j_+,j_-$
is $K$. If neither is $K$, the first new vertex lies in
$N_K(y,u;V)$. Otherwise it lies in $N_0(y,u;V)$.
Subsequent single-arc extensions use $N_0(v,u;V)$, and the
final two arcs are supplied by $N_{00}(v,w,u;V)$.
Each new vertex lies in $X$ and is $(3d,\pi)$-separated from
the other rim vertices of its wheel. All used or reserved
physical edges are excluded, except the two endpoint spokes
reserved for the current pair. Together with $w\to x$, $x\to y$ and the spokes
from $x$, $y$, $w$ and the internal vertices to $u$, the path forms a marked
$c$-wheel with hub $u$.

There are at most $N$ pairs per root $x\in T$ and at most $c$ internal choices per
pair, so $\sum_{v\in X}\ell_{\rm free}(v)\le cNh$ and
$\sum_{v\in X}\ell_{\rm use}(v)\le2cNh$.
For $h\ge1$, as $\pi$ is a bijection, the restriction
$\ell_{\rm use}(v),\ell_{\rm use}(\pi(v))<C_0h$
excludes at most $4cN/C_0=\beta_0N/20$ vertices.
For each $x\in T$, a vertex of $X$ is an auxiliary endpoint of at most four
assigned root arcs, at most eight assigned root arcs have an auxiliary endpoint in
$\{w,\pi^{-1}(w)\}$ for a given $w$, and each hub of $Z$ is assigned to at most one
pair. So, apart from free choices, the wheels at each root of $T$ contribute at
most $3c$, and those at $W$
at most $3|W|$ in total, to either degree at a vertex of $X\cup Z$. Each free choice
of $w$ or $\pi^{-1}(w)$ contributes at most three at $w$. For $h\ge1$ and
$z\in X\cup Z$, both $d_{\rm aux}(z;F_{\rm old})$ and $d_{\rm phys}(z;F_{\rm old})$ are
therefore at most $3|W|+3c|T|+3\lceil C_0h\rceil\le C_Dh$.
This proves \eqref{eq:cleanup:partial-degree:marked}, including
during the path construction. Of the at least $\beta_0N$ candidates in each
extension set, at most $\epsilon N+\beta_0N/20$ lie in $I$ or have reached the
usage limit. The new vertex must supply at most two arcs and its spoke to the hub.
Requiring these to be unused and unreserved excludes $O_c(C_Dh)$ further
candidates, and separation excludes $O_c(d)$ more. Since $h\le2\epsilon^2N$,
this leaves a choice in every extension set.

At each step, the chosen wheels lie in $\mathcal Q_0-F_{\rm old}$
and use no previously used physical edge. The construction covers every edge of $\mathcal Q_0$ incident with
$T\cup W$. Every wheel of $\mathcal P_D$ meets $T\cup W$ only at its root,
with all other vertices in $X\cup Z$, so no edge of $F_D$ is incident
with $(I\setminus T)\cup(J\setminus W)$. Together with the degree
bound above, this proves \eqref{eq:completion:deep-output:marked}.
If $h=0$, the packing is empty.
\end{proof}

Fix the packings in Claim~\ref{clm:protected:deep:marked}. Let $\mathcal Q' := (\mathcal Q-F_E-F_D)[V'\cup U']$, and let $\nu :=\gamma\epsilon/200$.

\begin{localclaim}\label{clm:protected:active:marked}
There is a physical-edge-disjoint marked $c$-wheel packing
in $\mathcal Q'$ with union $F_U$ such that
\begin{equation}
 E(\mathcal Q')\setminus E(\mathcal Q'[I'\cup J'])\subseteq E(F_U),
 \qquad \Delta_*(F_U[I'\cup J'])\le\nu N.
 \label{eq:completion:active-output:marked}
\end{equation}
\end{localclaim}
\begin{proof}
The proof has four steps. Step~1 reserves boundary arcs and spokes, and Step~2
finds an approximate wheel packing and covers every remaining arc and spoke with
both auxiliary endpoints in $X\cup Z$. Step~3 chooses factors and endpoint
assignments, all with pairwise disjoint physical edge sets, and Step~4 joins each
assigned pair by a path inside $I'$. We first verify the estimates for $\mathcal Q'$.

\paragraph{Bounds on the graph $\mathcal Q'$.}
Throughout this claim, let
\begin{equation*}
 V_0:=V',\quad U_0:=U',\quad A:=I',\quad B:=J',\quad
 n:=|V_0|,\quad a:=|A|,\quad P_0:=P[V_0].
\end{equation*}
Thus $n=n'=N-|T|$ and $a=m-|T|$. Set $h:=|T|+|W|$.
Since $\pi(T)=T$, the restriction $\pi|_{V_0}$ is a permutation
of $V_0$, with the same permutation distances between its vertices.
Let $G^j,H^j$ be the type-$j$ rim and spoke graphs of $\mathcal Q'$, with
$G:=G^0\mathbin{\dot\cup} G^K$ and $H:=H^0\mathbin{\dot\cup} H^K$.
Thus $X=V_0\setminus A=V\setminus I$ and
$Z=U_0\setminus B=U\setminus J$.
The size and degree bounds in \eqref{eq:protected:geometry:marked} and
\eqref{eq:family:protected-profiles:marked} give
\begin{equation*}
 \epsilon n/3\le a\le2\epsilon n,\qquad
 (\omega_{\rm est}/2)n\le|U_0|\le n,\qquad (\omega_{\rm est}/2)a\le|B|\le a.
\end{equation*}
The lower bounds for $|U_0|/n$ and $|B|/a$ follow from
$|W|\le2\epsilon m$ and $\epsilon\le\omega_{\rm est}/100$.
Subtracting the degree estimates into $T$ from those into $V$
and $I$, respectively, in \eqref{eq:family:protected-profiles:marked},
and using $d_{P_0}(v)\le n-1$ and $d_{P_0}(v;A)\le a$, gives
$2|U_0|/\varrho<2n$ and $2|B|/\varrho<2a$. The lower degree bounds give
$2|U_0|/\varrho\ge n/2$ and $2|B|/\varrho\ge a/2$.
Moreover,
\begingroup\displaywidowpenalty=10000
\begin{equation}
\begin{gathered}
 \delta(P_0)\ge(1/2+4\alpha)n,\qquad
 d_{P_0}(v)=2|U_0|/\varrho\pm \varepsilon_*n,\\
 d_{P_0}(v;A)\ge(1/2+4\alpha)a,\qquad
 d_{P_0}(v;A)=2|B|/\varrho\pm \varepsilon_*a\quad(v\in V_0).
\end{gathered}
\label{eq:family:cover-profiles:marked}
\end{equation}\endgroup
Indeed the errors after subtraction are at most
$\varepsilon_*(N+m)/4\le\varepsilon_*n$ and $\varepsilon_*m/2\le\varepsilon_*a$. For each $v\in V_0$, passing from $V$ to $V_0$ or from $I$ to $A$
decreases its degree into the respective set by $d_P(v;T)$, which is at
most $|T|\le2\epsilon m\le2\epsilon^2N$.
The initial $10\alpha$ margins leave the displayed $4\alpha$ margins.

Every edge of $\mathcal K$ is incident with $T\cup W$, so
$\mathcal K[V_0\cup U_0]=\varnothing$.
By \eqref{eq:completion:deep-output:marked},
$\operatorname{star}(E(F_D);A\cup B)=\varnothing$ and
$\Delta_*(F_D[V_0\cup U_0])\le C_Dh$.
Consequently
\begin{equation}
\begin{gathered}
 \Delta_*(\mathcal Q'\triangle\mathcal R[V_0\cup U_0])
 \le C_E\sqrt\xi N+C_Dh\le t_0n,\\
 \Delta_*(\operatorname{star}(\mathcal Q'\triangle\mathcal R[V_0\cup U_0];
                 A\cup B))
 \le C_E\sqrt\xi N\le t_0a.
\end{gathered}
\label{eq:completion:one-level-comparison:marked}
\end{equation}
We use the first bound for the packing pair $(V_0,U_0)$ and the second for the
local tuple $(A,B;V_0,U_0)$. The comparisons in Section~\ref{subsec:completion:marked-comparisons}, applied to
\eqref{eq:completion:one-level-comparison:marked} with the fixed functions $\omega_A$
on $\mathcal C^K_{c,3d}(P;A)$ and the fixed wheel weighting $w_0$ on $(V_0,U_0)$, turn
the cuts of Lemma~\ref{lem:completion:marked-near:balance} on $(V',U')$,
Lemma~\ref{lem:completion:marked-near:packing} and the
estimates of Lemmas~\ref{lem:completion:marked-near:nbhd} and~\ref{lem:completion:marked-near:local} on $(I',J';V',U')$ for
$\mathcal R$ into the bounds \ref{cover:marked:full} and \ref{cover:marked:local}
for $\mathcal Q'$ below.
The balance bounds in \ref{cover:marked:balance} are verified after the list.
\begin{enumerate}[label=\textup{(\roman*)}]
\item\label{cover:marked:full}
Writing $D':=2|U_0|/\varrho$, we have
$d_{G^0}^{\pm}(v)=pD'\pm\varepsilon_0n$ and
$d_{G^K}^{\pm}(v)=pD'/(c-1)\pm\varepsilon_0n$ for every $v\in V_0$.
With the fixed coefficients $w_0$, the potential wheel loads satisfy
$\widehat L_e=1\pm\varepsilon_0$ for
$e\in\mathfrak E^{\rm mark}(V_0,U_0)$.
The extension counts satisfy
$|\widehat U_C|\ge4\omega_{\rm est}n$ for $C\in\mathcal C^K_{c,3d}(P;V_0)$,
$|\mathcal C(u,u')|\ge4\omega_{\rm est}n^c$ for distinct $u,u'\in U_0$,
and $|\mathcal F_j(v,v';u,u')|\ge4\omega_{\rm est}n^{c-1}$ for
distinct $v,v'\in V_0$, distinct $u,u'\in U_0$ and $j\in\{0,K\}$.
For distinct $x,y\in V_0$, the intersection $N^+_{G^0}(x)\cap N^-_{G^0}(y)$ has size at least $\alpha p^2n$, and the bipartite representation of $G^0$ satisfies the
$(\delta_{\rm cut},4h_{\rm cut})$ large-cut condition.
The coefficients of $w_0$ retain their bounds in
\eqref{eq:protected:marked-weight-data}. For each $j\in\{0,K\}$, the bipartite representation of $G^j$ and the spoke graph $H^j$ both satisfy the
$(\omega_{\rm est},2\omega_{\rm est})$ large-cut condition.
\item\label{cover:marked:local}
On $(A,B;V_0,U_0)$, the intersection bounds
\eqref{eq:completion:marked-spoke-intersections} and
\eqref{eq:completion:marked-row-patterns}, and the hub bounds
\eqref{eq:completion:marked-hub-intersections} for
$|S_0|+|S_K|\le3$ hold with error $\varepsilon_1$.
The fixed functions $\omega_A$ retain their coefficient bounds,
and $\widehat Z^A_{v,u,j}=1\pm\varepsilon_1$ for
$v\in A$, $u\in U_0$, $j\in\{0,K\}$.
Moreover $|\mathcal C^A(u)|\ge\omega_{\rm est}a^c/2$ for
$u\in U_0$, and
$|\mathcal F_j^A(v,v';u)|\ge\omega_{\rm est}a^{c-1}/2$ for
distinct $v,v'\in A$, $u\in U_0$ and $j\in\{0,K\}$.
\item\label{cover:marked:balance}
For the balance differences in \eqref{eq:completion:marked-differences},
every $v\in V_0$ and $j\in\{+,-,K\}$ satisfy
$|a_{\mathcal Q'}^j(v)|\le\eta n$ and
$|a_{\mathcal Q'}^{j,A,B}(v)|\le\eta a$.
At every $u\in U_0$, we have $|a_{\mathcal Q'}^{\rm hub}(u)|\le\eta n$
and $|a_{\mathcal Q'}^{{\rm hub},A}(u)|\le\eta a$.
In the restricted differences, each degree counts neighbors only in $A$ on the rim side or in $B$ on the hub side.
In addition,
$a_{\mathcal Q'}^+(x)=a_{\mathcal Q'}^-(x)=a_{\mathcal Q'}^K(x)=0$
for $x\in X$, and $a_{\mathcal Q'}^{\rm hub}(z)=0$ for $z\in Z$.
\end{enumerate}
For $\mathcal R$, the bounds in \ref{cover:marked:full} and \ref{cover:marked:local}
hold with error $\varepsilon_*$, with twice the lower bounds on $|\widehat U_C|$, on the
cycle and path counts and on the intersections
$N^+_{R^0_{\mathcal R}}(x;V_0)\cap N^-_{R^0_{\mathcal R}}(y;V_0)$, and with
twice the second parameters of the large-cut conditions. The degree, neighborhood and
load targets and the coefficient bounds of $w_0$ and $\omega_A$ are the same. In the comparisons, $u_{\rm ch}$ is $t_0$
times the normalization in both bounds of
\eqref{eq:completion:one-level-comparison:marked}, so all normalized changes are
at most $C_{\rm ch}t_0$. Here
$C_{\rm ch}t_0\le\min\{\omega_{\rm est}/2,\alpha p_{\rm rim}^2/16\}$ and
$\varepsilon_*+C_{\rm ch}t_0\le\min\{\varepsilon_0,\varepsilon_1\}$ by the hierarchy.

For the balance bounds, whole-wheel removal preserves the
identities of $\mathcal R$. At roots in $X\cup Z$, $\mathcal K$
has no incidence. At $v\in A$ and $u\in B$, the contributions of $\mathcal K$ are
$a_{\mathfrak C-D}^{j,T,W}(v)$ and $a_{\mathfrak C-D}^{{\rm hub},T}(u)$. By
\eqref{eq:protected:marked-reference-errors}, Claim~\ref{clm:protected:inner:marked}
and $|a_D^{{\rm hub},T}(u)|\le(c-1)\Delta_*(D)$, their absolute values are at most
$(\delta_{\rm bal}+(c-1)C_{\rm cov}\xi)m\le\eta n$. Since $\mathcal K[V_0\cup U_0]=\varnothing$ and
$\operatorname{star}(E(F_D);A\cup B)=\varnothing$, the definitions of
$\mathcal Q'$, $A=I\setminus T$ and $B=J\setminus W$ give
\begin{equation*}
\begin{aligned}
 a_{\mathcal Q'}^{j,A,B}(v)
 &=a_{\mathcal R}^{j,I,J}(v)-a_{\mathcal R}^{j,T,W}(v)
   -a_{F_E}^{j,A,B}(v)
 &&(v\in V_0,\ j\in\{+,-,K\}),\\
 a_{\mathcal Q'}^{{\rm hub},A}(u)
 &=a_{\mathcal R}^{{\rm hub},I}(u)-a_{\mathcal R}^{{\rm hub},T}(u)
   -a_{F_E}^{{\rm hub},A}(u)
 &&(u\in U_0).
\end{aligned}
\end{equation*}
Each absolute value is at most
$2\eta_{\rm bal}m+(c-1)C_E\sqrt\xi N\le\eta a$, by
\eqref{eq:protected:marked-reference-errors}, Claim~\ref{clm:protected:deep:marked}
and $a\ge m/2\ge\epsilon N/4$.
The removed vertices $T\cup W$ are isolated in
$\mathcal R-\mathcal K-F_E-F_D$, so restriction to $V_0,U_0$
changes none of the full degree identities.

\paragraph{Step 1: Reserving three boundary subgraphs.}
We reserve random subgraphs $G_{\rm rsv}\subseteq G[X,A]$ and
$H_{\rm rsv}\subseteq H[X,B]\cup H[A,Z]$, where $G[X,A]$ consists of the arcs of both types with one
auxiliary endpoint in $X$ and one in $A$. The approximate packing avoids them, and
Step~2 uses them to extend the arcs and spokes left inside $X\cup Z$. The factors and
endpoint assignments of Step~3 then use the remaining spoke-neighbor sets and arc
index sets, which differ only slightly from those determined by the reserved edges,
so we need sampling results that remain valid after small changes to these sets and
further edge deletions.

For each $z\in Z$, let $Y_z:=N_{H^K}(z;A)$, $O_z:=N_{H^0}(z;A)$ and
$k_{\rm f}(z):=|Y_z|$. Each cycle of $\mathcal C^A(z)$ has its marked head in $Y_z$
and its other $c-1$ vertices in $O_z$, so $|\mathcal C^A(z)|\le|Y_z||O_z|^{c-1}$.
As $|Y_z|,|O_z|\le a$, the bound $|\mathcal C^A(z)|\ge\omega_{\rm est}a^c/2$ in
\ref{cover:marked:local} gives $|Y_z|,|O_z|\ge\omega_{\rm est}a/2$.
Thus $c_{\rm fac}a\le k_{\rm f}(z)\le a$.
We apply Lemma~\ref{lem:local:marked-hub-absorbers} to $\mathcal Q'[A\cup U_0]$ on
$(A,U_0,\pi|_A)$, with $a$, $z$, $3d$ and $c_{\rm fac}$ playing the roles of
$n$, $w$, $b$ and $\beta$. Its families at $z$ are $\mathcal C^A(z)$ and
$\mathcal F_j^A(v,v';z)$, so its hypotheses hold by \ref{cover:marked:local}.
For every root set in
$\mathcal R_{c-1}(Y_z,O_z)$, the lemma gives at least
$a_{\rm f}a^{c^2}\ge a_{\rm f}k_{\rm f}(z)^{c^2}$ paired absorbers.
The coefficient bounds of $\omega_A$ and $c_{\rm fac}a\le k_{\rm f}(z)\le a$ give
$\omega_{\rm est}c_{\rm fac}^{c-1}k_{\rm f}(z)^{1-c}
\le\omega_A(C)\le\omega_{\rm est}^{-1}k_{\rm f}(z)^{1-c}$.
Physical injectivity allows at most one arc of each type with given tail and head,
so each $c$-set supports at most $c!$ cycles of $\mathcal C^A(z)$.
The hierarchy gives
\begin{equation}\label{eq:completion:marked-boundary-input-errors}
    \varepsilon_1\le\eta_{\rm fr}^{\rm mark}/2,\qquad
    K_{\rm end}\bigl(\varepsilon_1+\varepsilon_*+(d+1)/a\bigr) \le E_{\rm end}/2,
\end{equation}
where $\varepsilon_*$ bounds the normalized degree errors in
\eqref{eq:family:cover-profiles:marked}.
This construction uses the fixed functions $\omega_A$ on
$\mathcal C^K_{c,3d}(P;A)$, whereas Claim~\ref{clm:protected:deep:marked}
uses $\omega_V$ on $\mathcal C^K_{c,3d}(P;V)$.

Set $\tau:=\gamma^4$ and $\gamma_0:=\tau^9=\gamma^{36}$, and let $\eta_{\rm pack}$ be the
parameter called $\eta$ in the degree balance conditions of
Lemma~\ref{lem:new:relative-marked-packing} for the parameters fixed for
$\varepsilon_{\rm rim},\varepsilon_{\rm load},\varepsilon_{\rm sp}$, with $\gamma_0$ playing the
role of $\gamma$.
At each $z\in Z$, Lemma~\ref{lem:new:bernoulli-factor} allows at most
$\zeta_{\rm fac}\tau k_{\rm f}(z)$ insertions and deletions in total in the sampled set,
within $Y_z\cup O_z$, and a forbidden graph of maximum degree at most the same number.
By the hierarchy and $k_{\rm f}(z)\ge c_{\rm fac}a$, this bound is at least $2\zeta_*\tau a$.
We retain each physical edge of $\mathcal Q'$ joining $X$ to $A$, $X$ to $B$, or $A$ to
$Z$ independently with probability $\tau$. Since $\pi(A)=A$ and $\pi(X)=X$, these
are the physical images of the arcs of $G[X,A]$ and the spokes of $H[X,B]$ and
$H[A,Z]$, and by physical injectivity and $E(H^0)\cap E(H^K)=\varnothing$ each is the image of
exactly one of them.
Let $G_{\rm rsv}$ consist of the arcs and $H_{\rm rsv}$ of the spokes with retained
images, with their directions and types. Thus $H_{\rm rsv}[X,B]$ and
$H_{\rm rsv}[A,Z]$ are the parts of $H_{\rm rsv}$ in $H[X,B]$ and in $H[A,Z]$.
Figure~\ref{fig:cover-down:reservoirs-and-extensions}(a) shows these reservoirs.
In the marked case its rim vertices are auxiliary and $G_{\rm rsv}$ consists of
typed arcs.

For $x\in X$ set
\begin{equation*}
\begin{aligned}
 k_x^{\rm pre}&:=d_{G^K}^-(x;A),&
 l_x^{\rm pre}&:=d_{G^K}^+(x;A),&
 s_x^{\rm pre}&:=d_H(x;B),\\
 k_x^{\rm sam}&:=d_{G_{\rm rsv}^K}^-(x;A),&
 l_x^{\rm sam}&:=d_{G_{\rm rsv}^K}^+(x;A),&
 s_x^{\rm sam}&:=d_{H_{\rm rsv}}(x;B).
\end{aligned}
\end{equation*}
The superscripts $\mathrm{pre}$ and $\mathrm{sam}$ refer to the counts
before and after the boundary sampling, respectively, and $G_{\rm rsv}^K$
is the marked-arc subgraph of $G_{\rm rsv}$.
For each $x\in V_0$ and $i\in[5]$, we use
\eqref{eq:completion:marked-endpoint-identities} with $B$ and $H^j$ playing the roles of $U$
and $H_{\rm ep}^j$. The identities express $Q_{x,i}$, $\mathcal N_{x,i}(a')$, its
intersection with $\mathcal N_{x,i}(a'')$, and $\ell_{x,i}(\mathcal M_{x,i}(u))$ in terms
of the neighborhoods and arc indices of $\mathcal Q'$ on $(A,B)$.
The vertex intersections in \ref{cover:marked:local} have error
$\varepsilon_1a$, and the hub intersections have error
$\varepsilon_1|B|$. They give \eqref{eq:endpoints:marked-input}
with $\varepsilon_1$ playing the role of $\varepsilon$, for every $x\in V_0$,
$a'\in\overline P_{x,i}$ and $u\in B$. The codegree bound applies
when $a''\notin\mathcal E_{x,i}(a')\cup\{a'\}$, with these sets
defined in $\mathcal Q'$ on $(A,B)$.
We apply Lemma~\ref{lem:new:marked-endpoint-counts} to $\mathcal Q'$ on $(A,B)$ with the
parameters fixed for $K_{\rm end}$ and $e_0$, and with $2|B|/\varrho$, $\varepsilon_1$
and $\varepsilon_*$ playing the roles of $D_A$, $\varepsilon$ and $\delta$. Its density
hypotheses hold for the densities $p,p_K,s,t$ of Section~\ref{subsec:completion:marked-plan}, as
$t=s/(c-1)$, $p_K=\varrho t/2$ and $p,p_K,s,t\ge\varrho_*t_*/2$. Its other hypotheses
hold by $\pi(A)=A$, the bounds on $|B|$ and $2|B|/\varrho$ above,
\eqref{eq:family:cover-profiles:marked} and \eqref{eq:endpoints:marked-input}.
By \eqref{eq:completion:marked-boundary-input-errors}, the error in
the lemma is at most $E_{\rm end}/2\le\min\{e_0,\eta_{\rm end}\}$. Hence for every $x\in X$
we have $k_x^{\rm pre}+l_x^{\rm pre}\le(3/c)s_x^{\rm pre}$, and
$c_{\rm end}a\le|P_{x,i}|,|Q_{x,i}|\le a$ for all $i\in[5]$, where the upper bounds hold
as $\ell_{x,i}$ is injective and $Q_{x,i}\subseteq B$.
The hub bounds \eqref{eq:completion:marked-hub-intersections} in
\ref{cover:marked:local} with $S_0=\{x\}$, $s\ge(c-1)\omega_{\rm est}$ and
$\varepsilon_1\le\omega_{\rm est}/2$ give
$s_x^{\rm pre}\ge|B\cap N_{H^0}(x)|\ge\omega_{\rm est}|B|\ge\beta_{\rm sp}a$, where
$\beta_{\rm sp}:=\omega_{\rm est}^2/2$.
For each fixed $x\in X$ and $i\in[5]$, an arc index in $P_{x,i}$ is retained when its
crossing rim arc lies in $G_{\rm rsv}$, and a hub in $Q_{x,i}$ is retained when its spoke to $x$
lies in $H_{\rm rsv}$. These decisions use distinct physical edges, so all indices in the two
parts are retained independently with probability $\tau$. Each part has size at least
$c_{\rm end}a$, so by Chernoff's inequality (Lemma~\ref{lem:prelim:chernoff}) the
probability that it retains fewer than $\tau c_{\rm end}a/2$ indices is at most
$\exp(-\tau c_{\rm end}a/8)$. A union bound gives this lower bound for all $10|X|$ parts
with probability $1-o(1)$.

We use $N_0(v,u;A)$ and $N_K(v,u;A)$ in $\mathcal Q'$,
as well as $N_{00}(v,w,u;A)$ for $v\ne w$ and
$N_{0K}(v,w,u;A)$ for $v\ne\pi(w)$, where $v,w\in V_0$ and $u\in U_0$.
In the first line of \eqref{eq:completion:marked-row-patterns},
supplied by \ref{cover:marked:local}, we take $J_j=\{u\}$ for each
$j\in\{0,K\}$. Using an outgoing type-$j$ arc at $v$ and a type-$j$
spoke to $u$ gives the estimate for $N_j(v,u;A)$. The next two lines
give the estimates for $N_{00}$ and $N_{0K}$, respectively.
Together with the hub intersections for $|S_0|+|S_K|\le3$,
these verify \eqref{eq:extensions:marked-vertex-input} and
\eqref{eq:extensions:marked-index-input} with $\varepsilon_1$ playing the role of $\varepsilon$.
We apply Lemma~\ref{lem:completion:marked-local-extensions} on $(A,B)$
with ambient sets $(V_0,U_0)$ and the parameters fixed for $\beta_*$. The degree
bounds in \eqref{eq:family:cover-profiles:marked} and $\pi(A)=A$ verify its
remaining hypotheses. This gives the extension lower
bounds before boundary sampling.
Let $\mathcal Q_{\rm bd}$ be the typed extended subgraph of
$\mathcal Q'$ with rim arcs $E(G[A])\cup E(G_{\rm rsv})$ and spokes
$E(H[A,B])\cup E(H_{\rm rsv}[A,Z])$, retaining their types.
For the remainder of this paragraph, the following extension
sets are evaluated in $\mathcal Q_{\rm bd}$:
\begin{equation*}
\begin{aligned}
 N_j(v,u;A)&\quad(v\in V_0,\ u\in U_0,\ j\in\{0,K\}),\\
 N_{00}(v,w,u;A)&\quad(v\in A,\ w\in V_0,\ u\in U_0,\ v\ne w),\\
 N_{0K}(v,w,u;A)&\quad(v\in A,\ w\in V_0,\ u\in U_0,\ v\ne\pi(w)).
\end{aligned}
\end{equation*}
Membership of a candidate $y\in A$ in these sets requires the spoke $yu$ to be present
in $\mathcal Q_{\rm bd}$, with type $j$ for $N_j$ and type $0$ for $N_{00}$ and
$N_{0K}$. The spokes of $H_{\rm rsv}[X,B]$ are used separately to choose
a hub for a prescribed rim arc in $X$.
In the last two lines, the arc from $v$ to the candidate lies inside $A$. So each
candidate requires at most one arc of $G_{\rm rsv}$ and one spoke of $H_{\rm rsv}[A,Z]$. Its other required
arcs and spokes lie inside $A\cup B$ and are unchanged. The cardinality conditions
defining $N_{00}$ and $N_{0K}$ ensure that their two physical rim edges are distinct.
For any one of these sets, let $Z_{\rm ext}$ be its size.
Since $\beta_0\le\omega_{\rm est}\beta_*\le\beta_*/2$, the preceding lower bounds give
$\mathbb E Z_{\rm ext}\ge2\beta_0\tau^2a$.
With the roots fixed, every candidate of the set in $\mathcal Q'$ requires the same number of crossing arcs and
spokes, each of them determines its candidate,
and each is retained according to its own indicator. Thus $Z_{\rm ext}$ is binomial, and
Chernoff's inequality (Lemma~\ref{lem:prelim:chernoff}) gives
$\Pr(Z_{\rm ext}<\beta_0\tau^2a)\le\exp(-\beta_0\tau^2a/4)$.
A union bound over the $O(N^3)$ displayed root tuples gives
these lower bounds simultaneously, including for roots chosen later.
The first line supplies the initial and intermediate path extensions.
The final two-edge connections use the last two lines, with the
preceding rim vertex $v\in A$.
For a rim arc $e=(x\to y,j)$ with $x,y\in X$, let
$B_e:=B\cap N_{H^0}(x)\cap N_{H^j}(y)$.
Applying~\eqref{eq:completion:marked-hub-intersections} to the $(3d,\pi)$-separated endpoints of $e$ gives $|B_e|=s s_j|B|\pm\varepsilon_1|B|\ge t^2|B|/2$,
where $s_0=s$ and $s_K=t$.
The number of $u\in B_e$ for which $H_{\rm rsv}$ retains the type-$0$ spoke $xu$ and the
type-$j$ spoke $yu$ has distribution $\operatorname{Bin}(|B_e|,\tau^2)$.
Chernoff's inequality (Lemma~\ref{lem:prelim:chernoff}) and a
union bound over the $O(N^2)$ arcs give, with probability $1-o(1)$,
\begin{equation}
 |\{u\in B_e:xu,yu\in E(H_{\rm rsv})\}|\ge t^2\tau^2|B|/4
 \quad(e\in E(G[X])).
 \label{eq:covering:sampled-hubs:marked}
\end{equation}
Since $|B|\ge\omega_{\rm est}a/2$, $t\ge t_*$ and
$\beta_0\le t_*^2\omega_{\rm est}/8$, this lower bound is at least
$\beta_0\tau^2a$.

For $z\in Z$, let $A_z:=N_{H_{\rm rsv}}(z;A)$ and $B_z:=\varnothing$.
For $x\in X$, let $B_x:=N_{H_{\rm rsv}}(x;B)$ and
$A_x:=N^+_{G_{\rm rsv}}(x;A)\cup N^-_{G_{\rm rsv}}(x;A)$.
For $i\in X\mathbin{\dot\cup} Z$, let $S_i:=A_i\cup\pi(A_i)\cup B_i$.
The sets $\pi(A_i)$ are included because a marked rim arc $v\to y$ inside $A$ has
physical edge $\{v,\pi(y)\}$, which matters for the cycle factors chosen at the hubs
in $Z$.
After the packing and the covering on $X\cup Z$, we form the same
union from the remaining boundary arcs and spokes. The sampled sets satisfy
\begin{equation}
 |S_i|\le80\tau a,\qquad |S_i\cap S_j|\le80\tau^2a\ (i\ne j),
 \qquad |\{i:v\in S_i\}|\le80\tau n.
 \label{eq:family:supports:marked}
\end{equation}
Fix $v\in A$. For $i\in X$, we have $v\in S_i$ precisely when $G_{\rm rsv}$
contains an arc with auxiliary endpoints $i$ and $y$ for some
$y\in\{v,\pi^{-1}(v)\}$. For $i\in Z$, the condition is that $H_{\rm rsv}$ contains a spoke
from $i$ to one of these two vertices.
If instead $v\in B$, then $v\in S_i$ precisely when $i\in X$ and $iv\in E(H_{\rm rsv})$.
For each $y$ there are at most four such arcs, one of each type and direction, and at
most one such spoke, as $E(H^0)\cap E(H^K)=\varnothing$. So for fixed $i,v$ at most eight
arcs or spokes of $\mathcal Q'$ can put $v$ in $S_i$, at most two if $i\in Z$, and at most
one if $v\in B$.
Each is retained with probability $\tau$. For distinct roots $i,j$, the arcs or
spokes at $i$ and at $j$ are distinct, so they have distinct physical images and a
pair of them is retained with probability $\tau^2$. Summing over $v$, with $|B|\le a$
and $|X|,|Z|\le n$, gives $\mathbb E|S_i|\le9\tau a$,
$\mathbb E|S_i\cap S_j|\le65\tau^2a$ and $\mathbb E|\{i:v\in S_i\}|\le10\tau n$.
These quantities depend on $O(n)$ indicators. Changing one indicator changes at most
one set $S_i$, by at most two vertices, and so changes each quantity by at most two.
McDiarmid's bounded-differences inequality
(Theorem~\ref{thm:prelim:bounded-differences}) with deviations $\tau a$, $\tau^2a$ and
$\tau n$, and a union bound over the $O(N^2)$ choices of $i,j,v$, give
\eqref{eq:family:supports:marked} with probability $1-o(1)$.

For each $z\in Z$, we apply the two-class case of
Lemma~\ref{lem:new:bernoulli-factor} to the cycles of $\mathcal C^A(z;\mathcal Q')$ with
the weights $\omega_A$, with the parameters fixed for $\eta_{\rm fr}^{\rm mark}$ and
$\zeta_{\rm fac}$, and with $Y_z$, $O_z$, $k_{\rm f}(z)$, $\tau$ and $A_z$ playing the
roles of $A$, $B_1$, $k$, $\rho$ and $U'$. Here $A_z$ is a vertex sample of
$Y_z\mathbin{\dot\cup} O_z$, as the spokes at $z$ are retained independently.
If $v\in Y_z$ then $j=K$, and if $v\in O_z$ then $j=0$.
Since the type-$j$ spoke $vz$ is present, including or omitting
its indicator gives the same cycle sum:
\begin{equation*}
 \sum_{\substack{C\in\mathcal C^A(z;\mathcal Q')\\v\in V(C)}}
       \omega_A(C)=\widehat Z^A_{v,z,j}(\mathcal Q').
\end{equation*}
Together with \eqref{eq:completion:marked-boundary-input-errors},
\ref{cover:marked:local} bounds the sum in the preceding display at every $v\in Y_z\cup O_z$
as required by Lemma~\ref{lem:new:bernoulli-factor} before sampling.
By \eqref{eq:completion:marked-spoke-intersections} with $J_j=\{z\}$, first for $j=K$ and then for $j=0$, we have
$|Y_z|=(t\pm\varepsilon_1)a$ and
$|O_z|=((c-1)t\pm\varepsilon_1)a$, so $(c-1)|Y_z|/2\le|O_z|\le2(c-1)|Y_z|$ by the
hierarchy. The exact ratio is needed only for the modified classes on which the factor
is chosen below.
For each $x\in X$ and $i\in[5]$, we apply
Theorem~\ref{thm:new:fresh-candidacy} to the endpoint assignment graph
$D_{x,i}$ of $\mathcal Q'$ at $x$ with the parameters fixed for
$\eta_{\rm end}$ and $\zeta_{\rm end}$, with $a$, $z_i$, $6d+1$ and $\tau$ playing the roles
of $N$, $p$, $b$ and $\rho$, and with the retained parts of $P_{x,i}$ and $Q_{x,i}$ as its
sampled sets. Its parts have sizes in
$[c_{\rm end}a,a]$, and $z_i\ge t\ge t_*$.
By \eqref{eq:endpoints:marked-counts} with error at most $E_{\rm end}/2\le\eta_{\rm end}$
and by \eqref{eq:endpoints:exceptional-bound}, its degree and codegree hypotheses hold.
Its quantity $s_R(x,i):=\min\{\lfloor\tau|P_{x,i}|\rfloor,
\lfloor\tau|Q_{x,i}|\rfloor\}$ is at least $\tau c_{\rm end}a/2$.
The theorem allows at most $\zeta_{\rm end}s_R(x,i)$ insertions and deletions in total in
the two sampled parts, and a deleted graph of maximum degree at most the same number.
By the hierarchy, this bound is at least $\zeta_*\tau a$.
If two applications require the same crossing arc or spoke, both use the same indicator.
Since $a=\Theta(N)$, a union bound over the $O(N)$ factor and endpoint
applications gives total failure probability $O(N^{-9})$.
Each degree in $G_{\rm rsv}$ or $H_{\rm rsv}$ is a sum of $O(n)$ independent indicators of
incident arcs or spokes, and its expectation is $\tau$ times the corresponding
crossing degree. The same holds when we specify a type or restrict rim arcs by
direction, or both. McDiarmid's bounded-differences
inequality (Theorem~\ref{thm:prelim:bounded-differences}) and a union bound give deviations of at most $\eta n$ for the total degrees
and $\eta a$ for degrees into $A$ or $B$, simultaneously with probability $1-o(1)$.
In particular,
\begin{equation*}
 k_x^{\rm sam}=\tau k_x^{\rm pre}\pm \eta a,\qquad
 l_x^{\rm sam}=\tau l_x^{\rm pre}\pm \eta a,\qquad
 s_x^{\rm sam}=\tau s_x^{\rm pre}\pm \eta a
  \quad(x\in X).
\end{equation*}
We fix an outcome satisfying all these bounds.

\paragraph{Step 2: Approximate wheel packing and covering the remaining edges on $X\cup Z$.}
We find the approximate packing in
$\mathcal Q^-:=\mathcal Q'-\mathcal Q'[A\cup B]-G_{\rm rsv}-H_{\rm rsv}$, which avoids the reservoirs
and the arcs and spokes inside $A\cup B$. Write
$(R^j)^-,(H^j)^-$ for its type-$j$ graphs and let
$R^-:=(R^0)^-\mathbin{\dot\cup}(R^K)^-$.
Let $j\in\{+,-,K\}$. With $\mathcal Q'$ fixed, the expected value of
$a^j_{\mathcal Q^-}(v)$ over the choice of $G_{\rm rsv}$ and $H_{\rm rsv}$ is
$-\tau a^{j,A,B}_{\mathcal Q'}(v)$ for $v\in X$, since $a^j_{\mathcal Q'}(v)=0$ there, and
$(1-\tau)(a^j_{\mathcal Q'}(v)-a^{j,A,B}_{\mathcal Q'}(v))$ for $v\in A$.
The condition $\pi(A)=A$ ensures that auxiliary and physical
rim endpoints give the same boundary classes. Each crossing spoke,
of either type, is reserved with probability $\tau$, so the same formulas,
with $a^{\rm hub}$ and $a^{{\rm hub},A}$, hold at $u\in Z$ and $u\in B$.
By \ref{cover:marked:balance}, these expectations have absolute value at most
$2\eta n$. The degree deviations fixed in Step~1 move each difference by at most
$c\eta n$ from its expectation, as $a^{\rm hub}$ has coefficients $1$ and $c-1$. Hence
$|a^j_{\mathcal Q^-}(v)|,|a^{\rm hub}_{\mathcal Q^-}(u)|\le(c+2)\eta n$ for all $v\in V_0$,
$u\in U_0$ and $j\in\{+,-,K\}$.
The deleted subgraph $\mathcal Q'[A\cup B]\cup G_{\rm rsv}\cup H_{\rm rsv}$
has $\Delta_*$ at most $C_{\rm cov}(\epsilon+\tau)n\le t_0n$.
To estimate the spokes of $\mathcal Q^-$, we compare them with
$H_j':=H^j_{\mathcal R}[V_0,U_0]$, with targets
$\varsigma_0:=s$ and $\varsigma_K:=s/(c-1)$.
Let $E'_x:=\{x\}\cup(N_{F_{\pi,\le3d}}(x)\cap V_0)$, so $|E'_x|\le6d+1$.
Restricting \eqref{eq:completion:marked-spoke-intersections} to $V_0$
and \eqref{eq:completion:marked-hub-intersections} to $U_0$ gives
\begin{equation*}
 \left|\bigcap_{u\in S}N_{H_j'}(u)\right|=\varsigma_j^{|S|}n\pm (\varepsilon_*N+|T|)\quad(S\subseteq U_0,\ 1\le|S|\le3),
\end{equation*}
\begin{equation*}
 \varsigma_j^{-2}|N_{H_j'}(x)\cap N_{H_j'}(y)|
 =|U_0|\pm\omega_{\rm est}^{-2}(\varepsilon_*|U|+|W|)
 \quad(x\in V_0,\ y\in V_0\setminus E'_x).
\end{equation*}
Here, $\varsigma_j\ge\omega_{\rm est}$ as $\omega_{\rm est}\le s/(c-1)$, $n\ge N/2$ and
$|U_0|\ge\omega_{\rm est}N/2$. Thus their normalized errors are at most
\begin{equation*}
 \eta_{\rm sp,0}:=\max\left\{\frac{\varepsilon_*N+|T|}{n},
 \frac{\varepsilon_*|U|+|W|}{\omega_{\rm est}^2|U_0|}\right\}
 \le4\omega_{\rm est}^{-3}(\varepsilon_*+\epsilon^2)\le\varepsilon_0/4.
\end{equation*}
As $N$ is large, $(6d+1)/n+1/|U_0|\le\varepsilon_0/4$.
Set $C_{\rm sp}:=\max\{3,4\omega_{\rm est}^{-3}\}$.
If $\Delta(H_j'\triangle\widetilde H_j')\le\upsilon n$,
the count $\bigl|\bigcap_{u\in S}N_{H_j'}(u)\bigr|$ for
$1\le |S|\le3$ changes by at most $3\upsilon n$.
The count $|N_{H_j'}(x)\cap N_{H_j'}(y)|$ for $y\notin E'_x$
changes by at most $2\upsilon n$. After division by $n$ and $\varsigma_j^2|U_0|$,
both changes are at most $C_{\rm sp}\upsilon$.

For each $j\in\{0,K\}$, the spoke graph $(H^j)^-$ of $\mathcal Q^-$ satisfies
$\Delta(H_j'\triangle(H^j)^-)\le\zeta_{\rm tot}n$, where
$\zeta_{\rm tot}:=\frac{C_E\sqrt\xi N+C_D(|T|+|W|)}{n}
+C_{\rm cov}(\epsilon+\tau)\le2t_0$.
Adding $(6d+1)/n$ and $1/|U_0|$ to the normalized error gives
\begin{equation*}
\eta_{\rm sp,0}+C_{\rm sp}\zeta_{\rm tot}
       +\frac{6d+1}{n}+\frac1{|U_0|}
 \le\varepsilon_0/4+2(\varepsilon_0/4)+\varepsilon_0/4
 =\varepsilon_0\le\varepsilon_{\rm sp}.
\end{equation*}
This verifies the spoke intersection estimates for $\mathcal Q^-$
and, with $6d+1$ playing the role of $D_{\rm exc}$, the bound
$(6d+1)/n+1/|U_0|\le\varepsilon_{\rm sp}$ required by
Lemma~\ref{lem:new:relative-marked-packing}.
For both rim types, passing from $\mathcal Q'$ to $\mathcal Q^-$ lowers every
indegree and outdegree by at most $t_0n$.
We apply Lemma~\ref{lem:completion:marked-wheel-changes} on
$(V_0,U_0)$ with $t_0n$ playing the role of $t$ and with the fixed coefficients $w_0$.
For each $e\in E_{\rm phys}(\mathcal Q^-)$, physical injectivity and
$E(H^0)\cap E(H^K)=\varnothing$ identify a unique typed arc or spoke with physical image $e$. Since this root is present,
including or omitting its indicator gives the same product.
Its potential load therefore equals its wheel load.
The rim-degree errors divided by $n$, and the edge-load errors,
are therefore at most
$\varepsilon_0+C_{\rm cov}t_0\le2\varepsilon_0
 \le\min\{\varepsilon_{\rm rim},\varepsilon_{\rm load}\}$.
For a cycle $C\in\mathcal C^K_{c,3d}(R^-)$, the compatible hubs are the hubs joined
to every vertex of $C$ by a spoke of the type prescribed at that vertex, that is,
$U_C(\mathcal Q^-)=\{u\in U_0:vu\in E((H^{t_C(v)})^-)
\text{ for all }v\in V(C)\}=\widehat U_C(\mathcal Q^-)$, and \eqref{eq:completion:marked-hub-change}
bounds the loss of these hubs by $ct_0n$.
Lemma~\ref{lem:completion:marked-wheel-changes} bounds the losses
in the common-cycle and path counts by $C_{\rm cov}t_0n^c$ and $C_{\rm cov}t_0n^{c-1}$.
Together with the lower bounds in \ref{cover:marked:full}, this gives
\begin{equation*}
\begin{aligned}
 |U_C(\mathcal Q^-)|&\ge(4\omega_{\rm est}-C_{\rm cov}t_0)n
                         \ge2\omega_{\rm est}n
       &&(C\in\mathcal C^K_{c,3d}(R^-)),\\
 |\mathcal C(u,u';\mathcal Q^-)|&\ge(4\omega_{\rm est}-C_{\rm cov}t_0)n^c
                         \ge2\omega_{\rm est}n^c
       &&(u\ne u'\in U_0).
\end{aligned}
\end{equation*}
For $j\in\{0,K\}$, distinct $v,v'\in V_0$ and distinct $u,u'\in U_0$
with $vu,vu',v'u,v'u'\in E((H^j)^-)$, they also give
$|\mathcal F_j(v,v';u,u';\mathcal Q^-)| \ge(4\omega_{\rm est}-C_{\rm cov}t_0)n^{c-1} \ge2\omega_{\rm est}n^{c-1}$. For
distinct $x,y\in V_0$, the intersection $N^+_{(R^0)^-}(x)\cap N^-_{(R^0)^-}(y)$ has size at least $\bigl(\alpha p^2-2t_0\bigr)n\ge(\alpha/2)p^2n$.
Since $\min\{n,|U_0|\}\ge\omega_{\rm est}n/2$, Lemma~\ref{lem:pr:cut-stability}
shows that the bipartite representation of $(R^0)^-$ satisfies the
$(\delta_{\rm cut},4h_{\rm cut}-2t_0/\omega_{\rm est})$ large-cut condition, and hence the
$(\delta_{\rm cut},2h_{\rm cut})$ one. It also shows that, for $j\in\{0,K\}$, the bipartite
representation of $(R^j)^-$ and the graph $(H^j)^-$ satisfy the
$(\omega_{\rm est},2\omega_{\rm est}-2t_0/\omega_{\rm est})$ large-cut condition, and hence
the $(\omega_{\rm est},\omega_{\rm est})$ one.
We apply Lemma~\ref{lem:new:relative-marked-packing} to $\mathcal Q^-$
on $(V_0,U_0,\pi|_{V_0})$, with the parameters fixed for
$\varepsilon_{\rm rim},\varepsilon_{\rm load},\varepsilon_{\rm sp}$, with $\gamma_0$, $3d$
and $2|U_0|/\varrho$ playing the roles of $\gamma$, $b$ and $D$, and with the
restriction of the fixed $w_0$ to the remaining marked wheels.
The spoke targets $s$ and $s/(c-1)$ play the roles of $\varsigma_0$ and $\varsigma_K$, with exception sets
$E'_x$ and exception bound $6d+1$. Here $p_{\rm rim}\le p\le1/200$, as $s\le1/100$.
Its size condition holds as $(\omega_{\rm est}/2)n\le|U_0|\le n$, its balance
condition as $(c+2)\eta n\le\eta_{\rm pack}n$, and the preceding degree, load,
neighborhood and cut estimates give its other hypotheses.
Let $F_{\rm ap}$ be the union of the resulting wheels. Then
\begin{equation*}
 \Delta_*(\mathcal Q^--F_{\rm ap})\le\gamma_0n,\qquad
 E(F_{\rm ap})\cap
 \bigl(E(\mathcal Q'[A\cup B])\cup E(G_{\rm rsv})\cup E(H_{\rm rsv})\bigr)
 =\varnothing.
\end{equation*}
In particular,
$(\mathcal Q'-F_{\rm ap})[X\cup Z]\subseteq\mathcal Q^--F_{\rm ap}$.
The degree bound applies to this graph on $X\cup Z$. The reserved
boundary subgraphs are still available.

Set $\gamma_{\rm cov}:=\gamma_0^{1/3}=\gamma^{12}$.
We extend each arc or spoke of
$(\mathcal Q'-F_{\rm ap})[X\cup Z]$ to a marked $c$-wheel,
successively and with disjoint physical edge sets. All additional
auxiliary endpoints of their arcs and spokes lie in $A\cup B$.
The extension sets used for these wheels are evaluated in
$\mathcal Q_{\rm bd}$.
For a prescribed rim arc $e=(x\to y,j)$, its hub $u\in B$
belongs to the set in \eqref{eq:covering:sampled-hubs:marked}.
The remaining path from $y$ to $x$ has length $c-1$, with
its internal vertices in $A$. Its first new vertex lies in
$N_K(y,u;A)$ if $j=0$, and in $N_0(y,u;A)$ if $j=K$.
Subsequent single-arc extensions use $N_0(v,u;A)$ and the final
two arcs are supplied by $N_{00}(v,x,u;A)$.

For a prescribed spoke $xz$, the hub remains $z$, the other
rim vertices lie in $A$, and their spokes belong to $H_{\rm rsv}$.
If $xz$ is unmarked, the first new vertex lies in $N_K(x,z;A)$,
subsequent single-arc extensions use $N_0(v,z;A)$, and the last
two arcs are supplied by $N_{00}(v,x,z;A)$.
If $xz$ is marked, the first new vertex lies in $N_0(x,z;A)$,
all subsequent single-arc extensions use $N_0$, and the final
two arcs are supplied by $N_{0K}(v,x,z;A)$.
These constructions produce cycles of length $c$ with exactly
one marked arc and the required spoke type at every rim vertex.
As these extension sets are evaluated in $\mathcal Q_{\rm bd}$, every rim arc
of these wheels between $X$ and $A$ belongs to $G_{\rm rsv}$.
The rim vertices of each wheel are $(3d,\pi)$-separated,
which gives $v\ne x$ or $v\ne\pi(x)$ at the respective closures.
Since $c\ge8$, the first extension and the final two arcs
occupy distinct positions.
In this construction, let $f_{\rm cov}(v)$ count previous free
choices of $v\in A$ as an auxiliary rim vertex and
$g_{\rm cov}(u)$ previous free choices of $u\in B$ as a hub.
Let $L_{\rm cov}(v):=f_{\rm cov}(v)+f_{\rm cov}(\pi^{-1}(v))$.
We may choose $v\in A$ freely as an auxiliary rim vertex only while
$L_{\rm cov}(v),L_{\rm cov}(\pi(v))<\sqrt{\gamma_0}n$,
and $u\in B$ freely as a hub only while $g_{\rm cov}(u)<\sqrt{\gamma_0}n$.
The counts start at zero. Each vertex of $X\cup Z$ is incident with at most
$\gamma_0n$ prescribed arcs and spokes, so there are at most $2\gamma_0n^2$ of them
and at most $2c\gamma_0n^2$ free choices. As $\sum_vL_{\rm cov}(v)$ is at most twice the
number of free choices of auxiliary rim vertices, these restrictions exclude at most
$8c\sqrt{\gamma_0}n\le C_{\rm cov}\sqrt{\gamma_0}n$ candidates.
A physical edge at a rim vertex $v$ is the image of an arc or spoke at $v$ or at
$\pi^{-1}(v)$, and $\pi(X)=X$. Each vertex of $X\cup Z$ lies in at most $\gamma_0n$ of
the wheels and has degree at most $c$ in each. Each $v\in A$ has degree at most three in
each wheel for which it was chosen freely as an auxiliary rim vertex, and
$L_{\rm cov}(v)\le\lceil\sqrt{\gamma_0}n\rceil$. Each $u\in B$ is a hub at most
$\lceil\sqrt{\gamma_0}n\rceil$ times.
Hence every partial union $F$ of the wheels constructed in this step satisfies
$\Delta_*(F)\le C_{\rm cov}\sqrt{\gamma_0}n$.
Each free choice of a hub or rim vertex needs arcs or spokes to at most three
vertices already in its wheel, so the physical edges used earlier exclude at most
$3C_{\rm cov}\sqrt{\gamma_0}n$ further candidates. Separation from the rim
vertices already in the current wheel excludes at most
$\Lambda_{\rm sep}:=4(c+1)(6d+3)$ more.
By the hierarchy and $a\ge\epsilon n/3$, we have
$4C_{\rm cov}\sqrt{\gamma_0}n+\Lambda_{\rm sep}\le\beta_0\tau^2a/2$, and
$C_{\rm cov}\sqrt{\gamma_0}\le\gamma_{\rm cov}$.
Thus every extension set and set of candidate hubs retains at
least $\beta_0\tau^2a/2$ choices.
Each wheel meets $\mathcal Q'[X\cup Z]$ only in its prescribed edge.
Let $F_{\rm cov}$ be their union and
$\mathcal Q_{\rm rem}:=\mathcal Q'-F_{\rm ap}-F_{\rm cov}$.
We have
\begin{equation}
 \mathcal Q_{\rm rem}[X\cup Z]=\varnothing,\qquad
 \Delta_*(F_{\rm cov})\le \gamma_{\rm cov}n.
 \label{eq:completion:marked-boundary-remainder}
\end{equation}

\paragraph{Step 3: Selecting factors and endpoint assignments for the boundary.}
We choose marked cycle factors at the hubs in $Z$ and endpoint assignments at the
rim vertices in $X$, with pairwise disjoint physical edge sets. All of them are
selected together, by one application of Lemma~\ref{lem:new:bounded-degree-selection},
and they come from the sampling results of Step~1, which remain valid for the
remaining sets.
Let $G_{\rm rem}^j,H_{\rm rem}^j$ be the type-$j$ rim and spoke graphs of
$\mathcal Q_{\rm rem}$, and set
$G_{\rm rem}:=G_{\rm rem}^0\mathbin{\dot\cup} G_{\rm rem}^K$ and
$H_{\rm rem}:=H_{\rm rem}^0\mathbin{\dot\cup} H_{\rm rem}^K$.
The boundary edges now lie in $G_{\rm rem}[X,A]$,
$H_{\rm rem}[X,B]$ and $H_{\rm rem}[A,Z]$.
Removing whole wheels preserves the full balance identities at $X\cup Z$
in \ref{cover:marked:balance}. Since
$\mathcal Q_{\rm rem}[X\cup Z]=\varnothing$, these identities are
\begin{equation}
\begin{aligned}
 d_{G_{\rm rem}}^+(x;A)&=d_{G_{\rm rem}}^-(x;A)=d_{H_{\rm rem}}(x;B),\qquad
 d_{G_{\rm rem}^K}^-(x;A)=d_{H_{\rm rem}^K}(x;B) &&(x\in X),\\
 d_{H_{\rm rem}^0}(z;A)&=(c-1)d_{H_{\rm rem}^K}(z;A) &&(z\in Z).
\end{aligned}
\label{eq:completion:marked-boundary-divisibility}
\end{equation}
Thus the incoming arcs, outgoing arcs and spokes at each
$x\in X$ form three equally sized index sets, and the incoming
marked arcs and marked spokes have equal counts. At each
$z\in Z$, the unmarked and marked spoke counts satisfy the $(c-1):1$ balance.

For $x\in X$, let
$A_x':=N^+_{G_{\rm rem}}(x;A)\cup N^-_{G_{\rm rem}}(x;A)$
and $B_x':=N_{H_{\rm rem}}(x;B)$. For $z\in Z$, let
$A_z':=N_{H_{\rm rem}}(z;A)$ and $B_z':=\varnothing$.
For $i\in X\mathbin{\dot\cup} Z$, let $S_i':=A_i'\cup\pi(A_i')\cup B_i'$.
These sets contain the physical endpoints of the edges selected at each root by
Lemma~\ref{lem:new:bounded-degree-selection} below.
A boundary edge present in $\mathcal Q_{\rm rem}$ but absent
from its reserved sample belongs to $\mathcal Q^--F_{\rm ap}$.
A reserved boundary edge absent from $\mathcal Q_{\rm rem}$
belongs to $F_{\rm cov}$. Thus, with
$L_{\rm ch}:=C_{\rm cov}(\gamma_0+\gamma_{\rm cov})n$,
\begin{equation*}
|S_i'\triangle S_i|\le L_{\rm ch} \quad (i\in X\mathbin{\dot\cup} Z),\qquad |\{i:v\in S_i'\triangle S_i\}|\le L_{\rm ch} \quad (v\in A\mathbin{\dot\cup} B).
\end{equation*}
The second bound uses the degree bounds at both $v$ and
$\pi^{-1}(v)$ when $v\in A$.
By the hierarchy and $a\ge\epsilon n/3$, we have
$L_{\rm ch}\le\min\{\zeta_*\tau a,\tau^2a\}$. The first display gives
\begin{equation*}
 |S_i'\cap S_j'|\le|S_i\cap S_j|+2L_{\rm ch}\quad(i\ne j),\qquad
 |\{i:v\in S_i'\}|\le|\{i:v\in S_i\}|+L_{\rm ch}.
\end{equation*}
Together with \eqref{eq:family:supports:marked}, these give
$|S_i'\cap S_j'|\le82\tau^2a$ for $i\ne j$ and $|\{i:v\in S_i'\}|\le81\tau n$.

The factor and endpoint sampling results also require bounds on
changes to the typed neighbor classes and arc index sets.
For each $D_{x,i}$, write $P_{x,i}^{\rm sam},Q_{x,i}^{\rm sam}$ for the sampled sets of arcs and hubs, respectively, and $P_{x,i}^{\rm rem},Q_{x,i}^{\rm rem}$ for their counterparts in $\mathcal Q_{\rm rem}$. Counting the changed boundary incidences above gives
\begin{equation}
\begin{aligned}
 \sum_{j\in\{0,K\}}
 |N_{H_{\rm rem}^j}(z;A)\triangle N_{H_{\rm rsv}^j}(z;A)|
       &\le L_{\rm ch} &&(z\in Z),\\
 |P_{x,i}^{\rm rem}\triangle P_{x,i}^{\rm sam}|
 +|Q_{x,i}^{\rm rem}\triangle Q_{x,i}^{\rm sam}|
       &\le L_{\rm ch} &&(x\in X,\ i\in[5]).
\end{aligned}
\label{eq:completion:marked-boundary-class-changes}
\end{equation}
Here, $H_{\rm rsv}^j$ is the type-$j$ subgraph of $H_{\rm rsv}$.
The first inequality bounds the total change in the two spoke-neighbor sets at $z$ for Lemma~\ref{lem:new:bernoulli-factor}. The second bounds the total change in the two parts of $D_{x,i}$ for Theorem~\ref{thm:new:fresh-candidacy}.
All modified classes remain subsets of their original classes
in $\mathcal Q'$, since $\mathcal Q_{\rm rem}\subseteq\mathcal Q'$.

For $x\in X$ set
\begin{equation*}
 k_x^{\rm rem}:=d_{G_{\rm rem}^K}^-(x;A),\qquad
 l_x^{\rm rem}:=d_{G_{\rm rem}^K}^+(x;A),\qquad
 s_x^{\rm rem}:=d_{H_{\rm rem}}(x;B).
\end{equation*}
The degree bounds used in \eqref{eq:completion:marked-boundary-class-changes} also give
\begin{equation*}
 \max\bigl\{
 |k_x^{\rm rem}-k_x^{\rm sam}|+|l_x^{\rm rem}-l_x^{\rm sam}|,
 |s_x^{\rm rem}-s_x^{\rm sam}|\bigr\}
 \le C_{\rm cov}(\gamma_0+\gamma_{\rm cov})n.
\end{equation*}
By the hierarchy and $a\ge\epsilon n/3$,
$2\eta a+C_{\rm cov}(\gamma_0+\gamma_{\rm cov})n \le\frac{\beta_{\rm sp}\tau a}{40} +\frac{\beta_{\rm sp}\tau\epsilon n}{120} \le\frac{\tau s_x^{\rm pre}}{20}$.
Thus
\begin{equation*}
 k_x^{\rm rem}+l_x^{\rm rem}
 \le\tau(k_x^{\rm pre}+l_x^{\rm pre})+\frac{\tau s_x^{\rm pre}}{20},
 \qquad s_x^{\rm rem}\ge\frac{19\tau s_x^{\rm pre}}{20}.
\end{equation*}
In particular,
\begin{equation}
 \frac{k_x^{\rm rem}+l_x^{\rm rem}}{s_x^{\rm rem}}
 \le\frac{3/c+1/20}{19/20}\le\frac{17}{38}<\frac12
 \quad(x\in X).
 \label{eq:covering:marked-remaining-ratio}
\end{equation}
For the endpoint assignment graphs of $\mathcal Q_{\rm rem}$,
\eqref{eq:completion:marked-boundary-divisibility} and
\eqref{eq:covering:marked-remaining-ratio} give the size
hypotheses of Lemma~\ref{lem:four:typed-pairing}.
The maps $\ell_{x,i}$ play the roles of $\ell_A$ and $\ell_X$ in that lemma, and send an
incoming arc $(v\to x,j)$ or an outgoing arc $(x\to v,j)$ to $v$. Physical injectivity
of $\mathcal Q_{\rm rem}$ allows at most one arc of each form for each $j\in\{0,K\}$. Thus
each vertex is the image of at most two incoming arcs and at most two outgoing arcs,
giving the preimage bounds $|\ell_A^{-1}(v)|,|\ell_X^{-1}(v)|\le2$ required there.

Each part $P_{x,i}^{\rm rem},Q_{x,i}^{\rm rem}$ has size at
least $\tau c_{\rm end}a/4$, by the sampled size bounds and
$\zeta_*\le c_{\rm end}/4$. Also $s_x^{\rm rem}\le2\tau a$,
so each part has size at least $(c_{\rm end}/8)s_x^{\rm rem}$.
Theorem~\ref{thm:new:fresh-candidacy} gives minimum degree at least
$\frac{t_*}2\frac{c_{\rm end}}8s_x^{\rm rem}
\ge2\lambda_{\rm pair}s_x^{\rm rem}$.
Each part has size at most $s_x^{\rm rem}$, so cut sides of
size at least $\epsilon_{\rm pair}s_x^{\rm rem}$ meet that
theorem's relative size thresholds. Their cut density is at
least $t_*/2\ge\lambda_{\rm pair}$.
By \eqref{eq:completion:marked-boundary-class-changes} and $L_{\rm ch}\le\zeta_*\tau a$,
these bounds hold for the subgraph of $D_{x,i}$ induced by
$P_{x,i}^{\rm rem}\cup Q_{x,i}^{\rm rem}$, also after the deletion of any graph of maximum
degree at most $\zeta_{\rm end}s_R(x,i)$. Below we verify this degree bound for the
combined deletions due to $F_{\rm cov}[A\cup B]$, the forbidden graph of
Lemma~\ref{lem:new:bounded-degree-selection} at $x$ and the earlier choices at $x$.
We apply Lemma~\ref{lem:four:typed-pairing} with $s_x^{\rm rem}$, $3d$, $2$, $1/2$,
$\lambda_{\rm pair}$ and $\epsilon_{\rm pair}$ playing the roles of $s$, $b$, $M$,
$\kappa$, $\lambda$ and $\epsilon$, as $s_x^{\rm rem}\ge19\tau\beta_{\rm sp}a/20$ and $N$
is large.
It gives bijections from the incoming and outgoing arc index
sets to the spoke index set at $x$.
For each $z\in Z$, we use the two-class case of
Lemma~\ref{lem:new:bernoulli-factor} as above, with
$U_z'':=N_{H_{\rm rem}^K}(z;A)\mathbin{\dot\cup} N_{H_{\rm rem}^0}(z;A)$ playing the role of $U''$.
Here, $U_z''\subseteq Y_z\mathbin{\dot\cup} O_z$, and
\eqref{eq:completion:marked-boundary-divisibility} gives
$|U_z''\cap O_z|=(c-1)|U_z''\cap Y_z|$.
Together with \eqref{eq:completion:marked-boundary-class-changes}, the lemma gives,
for every graph $F$ with $\Delta(F)\le\zeta_{\rm fac}\tau k_{\rm f}(z)$ on the set
$V_{\rm phys}$ of the lemma for the cycles of $\mathcal C^A(z;\mathcal Q')$, a marked cycle
factor on
$U_z''$ consisting of these cycles whose physical rim edges avoid $F$. We next verify the deletion
bounds needed to choose the factors and endpoint assignments
with disjoint physical edges.
For $z\in Z$, each such marked cycle factor on $U_z''$ whose rim arcs lie in
$G_{\rm rem}$ gives a graph on $S_z'$ whose edges are the physical images of its rim
arcs.
Let $\mathcal F_z$ consist of these graphs.
For $x\in X$, let $\mathcal F_x$ consist of the graphs of
endpoint spokes associated with the bijections supplied by
Lemma~\ref{lem:four:typed-pairing} in $\mathcal Q_{\rm rem}$.
For these bijections and in Step~4, $A_j(x)$ and $X_j(x)$ are the incoming and outgoing
type-$j$ arcs of $\mathcal Q_{\rm rem}$ at $x$ with other endpoint in $A$, and
$Y_j(x):=N_{H_{\rm rem}^j}(x;B)$, so that $Y_0(x)\mathbin{\dot\cup} Y_K(x)=B_x'$. The graphs
$D_{x,i}$, their parts $P_{x,i},Q_{x,i}$ and the numbers $s_R(x,i)$ remain those of
$\mathcal Q'$ from Step~1.
For such a pair of bijections, write
$g_x^{-1}(u)=(x\to y_u,j_+(u))$ and
$f_x^{-1}(u)=(w_u\to x,j_-(u))$ for each
$u\in Y_0(x)\cup Y_K(x)$. The corresponding graph has edge set
$\{y_uu,w_uu:u\in Y_0(x)\cup Y_K(x)\}$.
For each graph in $\mathcal F_z$ we fix one marked cycle factor giving
that graph. For each graph in $\mathcal F_x$ we fix one pair of bijections giving its endpoint spokes.

Every member of $\mathcal F_x$ has degree at most four at each
$v\in A$, because $v$ is the image under the maps $\ell_{x,i}$ of at most two incoming and two
outgoing arcs. Its degree at each $u\in B$ is at most two.
A member of $\mathcal F_z$ has maximum degree at most two, since
the auxiliary cycles are vertex-disjoint, $\pi$ is a bijection,
and $O_z\cap\pi(Y_z)=\varnothing$ by \eqref{eq:completion:successor-disjointness},
which $\mathcal Q'$ inherits from $\mathcal R$.
Thus all candidates have maximum degree at most four.

Since $F_{\rm ap}[A\cup B]=\varnothing$, we have
$\mathcal Q_{\rm rem}[A\cup B]
=\mathcal Q'[A\cup B]-F_{\rm cov}[A\cup B]$.
Let $J_{\rm int}$ be the simple graph on $A\mathbin{\dot\cup} B$ with
edge set $E_{\rm phys}(\mathcal Q'[A\cup B])$.
Every member of $\mathcal F_i$ is a subgraph of $J_{\rm int}[S_i']$.
We apply Lemma~\ref{lem:new:bounded-degree-selection} in $J_{\rm int}$,
with $n_S:=a+|B|$, $4$ and $p_{\rm sel}:=300\tau/\epsilon<1$ playing the roles of
$n$, $D_0$ and $p$, and with the sets $S_i'$.
Since $a\ge\epsilon n/3$ and $a\le n_S=a+|B|\le2a$,
we have $81\tau n\le p_{\rm sel}n_S$ and
$82\tau^2a\le p_{\rm sel}^2n_S$.
The bounds above on the number of sets $S_i'$ containing each vertex
and on their pairwise intersections therefore verify the membership
and intersection hypotheses of Lemma~\ref{lem:new:bounded-degree-selection}. For its last hypothesis,
fix $i\in X\mathbin{\dot\cup} Z$ and any subgraph $J_i\subseteq J_{\rm int}[S_i']$
with $\Delta(J_i)\le4p_{\rm sel}^{3/2}n_S$.
We must find $t_{\rm sel}:=\lceil4p_{\rm sel}^{3/2}n_S\rceil$
members of $\mathcal F_i$ with pairwise disjoint physical edge sets,
all avoiding $J_i$.
At each choice, let $J_{\rm forb}$ be the graph on $A\cup B$ whose edge set
is the union of $E(J_i)$, the edge sets of the previously chosen members
of $\mathcal F_i$, and $E_{\rm phys}(F_{\rm cov}[A\cup B])$. Its maximum degree is at most
$D_{\rm del}:=4p_{\rm sel}^{3/2}n_S+4t_{\rm sel}+\gamma_{\rm cov}n
\le40p_{\rm sel}^{3/2}a+4+\gamma_{\rm cov}n$.
In each endpoint graph $D_{x,j}$, the forbidden edges are precisely
the pairs $a'u$ for which $\ell_{x,j}(a')u\in E(J_{\rm forb})$.
A vertex in its arc index class loses at most $D_{\rm del}$ neighbors.
Since $\ell_{x,j}$ is injective, a hub vertex also loses at most $D_{\rm del}$
neighbors. The hierarchy gives $D_{\rm del}<\zeta_*\tau a$.
For every $x\in X$ and $j\in[5]$, the forbidden subgraph of
$D_{x,j}$ therefore has maximum degree at most
$\zeta_{\rm end}s_R(x,j)$.
For each $z\in Z$, the graph $J_{\rm forb}[V_{\rm phys}]$, where $V_{\rm phys}$ is the set
of Lemma~\ref{lem:new:bernoulli-factor} for the cycles of $\mathcal C^A(z;\mathcal Q')$, has
maximum degree at most $D_{\rm del}\le\zeta_{\rm fac}\tau k_{\rm f}(z)$.
By physical injectivity, a factor whose physical rim edges avoid $J_{\rm forb}$ has its
rim arcs in $G_{\rm rem}$, as $E_{\rm phys}(F_{\rm cov}[A\cup B])\subseteq E(J_{\rm forb})$
and $F_{\rm ap}[A\cup B]=\varnothing$.
Together with \eqref{eq:completion:marked-boundary-class-changes},
these bounds allow another factor from
Lemma~\ref{lem:new:bernoulli-factor} when $i\in Z$,
and another endpoint assignment using
Theorem~\ref{thm:new:fresh-candidacy} and
Lemma~\ref{lem:four:typed-pairing} when $i\in X$.
Lemma~\ref{lem:new:bounded-degree-selection} therefore selects one
graph $F_i\in\mathcal F_i$ for each $i\in X\mathbin{\dot\cup} Z$, with
pairwise disjoint physical edge sets and
$\Delta(\bigcup_iF_i)\le4p_{\rm sel}n_S\le4800\tau n\le C_{\rm cov}\tau n$.
For each $z\in Z$, we adjoin the spokes $zv$, $v\in U_z''$, to the marked
cycle factor fixed for $F_z$, obtaining marked $c$-wheels.
The cycles of this factor are vertex-disjoint, so their rim arcs are distinct and, as
$\mathcal R$ is physically injective, have distinct physical images.

\paragraph{Step 4: Completing the assigned paths inside $A$.}
For each $x\in X$, let $f_x,g_x$ be the pair of bijections fixed for the
selected graph $F_x\in\mathcal F_x$. For $u\in Y_0(x)\cup Y_K(x)$, write
$g_x^{-1}(u)=(x\to y,j_+)$ and $f_x^{-1}(u)=(w\to x,j_-)$.
These bijections give $\operatorname{dist}_\pi(y,w)>3d$,
$yu\in E(H_{\rm rem}^{j_+})$ and $wu\in E(H_{\rm rem}^0)$.
To complete the wheel with hub $u$ and prescribed arcs
$w\to x$ and $x\to y$, we need a directed path of length $c-2$
from $y$ to $w$ inside $A$.
All endpoint spokes $yu,wu$ are reserved for their pairs before
any internal path vertex is chosen. The extension sets used for these
paths are evaluated in $\mathcal Q'$.
The identities $f_x(A_K(x))=Y_K(x)$ and
$g_x(X_K(x))\subseteq Y_0(x)$ imply that at most one of
$j_+,j_-$ is $K$. If neither is $K$, the first new vertex lies in
$N_K(y,u;A)$. Otherwise it lies in $N_0(y,u;A)$.
The subsequent single-arc extensions use $N_0(v,u;A)$, and the final
two arcs are supplied by $N_{00}(v,w,u;A)$.
Separation from the other rim vertices of the current wheel
ensures $v\ne w$.
These extension sets require only arcs inside $A$ and spokes in $A\times B$,
so none of them were sampled in the boundary reservation.
Lemma~\ref{lem:completion:marked-local-extensions} gives at least
$\beta_0a$ candidates before used and reserved edges are excluded.
Since $c\ge8$, the first arc and final two arcs of a path of
length $c-2$ occupy distinct positions.
Figure~\ref{fig:cover-down:marked-endpoint-completion} illustrates
the three possibilities for $(j_-,j_+)$.

\begin{figure}[htbp]
\centering
\begin{tikzpicture}[x=1cm,y=1cm,font=\small,>=stealth,
 rim/.style={circle,fill=black,inner sep=1.4pt},
 hub/.style={rectangle,fill=black,inner sep=1.7pt},
 arc/.style={->,black!70,thick},
 spoke/.style={black!40,thin},
 marked/.style={red!70!black,very thick},
 tag/.style={fill=white,inner sep=1pt,font=\scriptsize}]
\foreach \case/\offset/\jm/\jp in {1/2.1/K/0,2/6.65/0/K,3/11.2/0/0} {
\begin{scope}[shift={(\offset,0)}]
\node at (0,2.35) {$(j_-,j_+)=(\jm,\jp)$};
\coordinate (x) at (0,1.65);
\coordinate (y) at (1.65,.65);
\coordinate (v1) at (1.65,-.55);
\coordinate (v2) at (1,-1.6);
\coordinate (v3) at (0,-1.95);
\coordinate (v4) at (-1,-1.6);
\coordinate (v5) at (-1.65,-.55);
\coordinate (z) at (-1.65,.65);
\coordinate (u) at (0,-.1);
\foreach \v in {x,y,v1,v2,v3,v4,v5,z} {\draw[spoke] (u)--(\v);}
\draw[arc] (v1)--(v2);
\draw[arc] (v2)--(v3);
\draw[arc] (v3)--(v4);
\draw[arc] (v4)--(v5);
\draw[arc] (v5)--(z);
\ifnum\case=1
 \draw[arc,marked] (z)--node[tag,above left] {$K$} (x);
 \draw[arc] (x)--(y);\draw[arc] (y)--(v1);
 \draw[marked] (u)--node[tag,right] {$K$} (x);
\fi
\ifnum\case=2
 \draw[arc] (z)--(x);
 \draw[arc,marked] (x)--node[tag,above right] {$K$} (y);
 \draw[arc] (y)--(v1);
 \draw[marked] (u)--node[tag,below right] {$K$} (y);
\fi
\ifnum\case=3
 \draw[arc] (z)--(x);\draw[arc] (x)--(y);
 \draw[arc,marked] (y)--node[tag,right] {$K$} (v1);
 \draw[marked] (u)--node[tag,below] {$K$} (v1);
\fi
\foreach \v in {x,y,v1,v2,v3,v4,v5,z} {\node[rim] at (\v) {};}
\node[hub,label={[font=\scriptsize,fill=white,inner sep=1pt]below:$u\in B$}] at (u) {};
\node[above] at (x) {$x\in X$};
\node[right] at (y) {$y$};\node[left] at (z) {$w$};
\end{scope}
}
\node[font=\scriptsize] at (6.65,-2.55)
 {The directed path from $y$ to $w$ has $c-2$ arcs and all its vertices in $A$.};
\end{tikzpicture}
\caption{The three possibilities for completing the auxiliary rim at $x$,
illustrated with $c=8$. The assigned arcs are $w\to x$ and $x\to y$.
Marked arcs and spokes are labeled $K$, and all others have type $0$.}
\label{fig:cover-down:marked-endpoint-completion}
\end{figure}
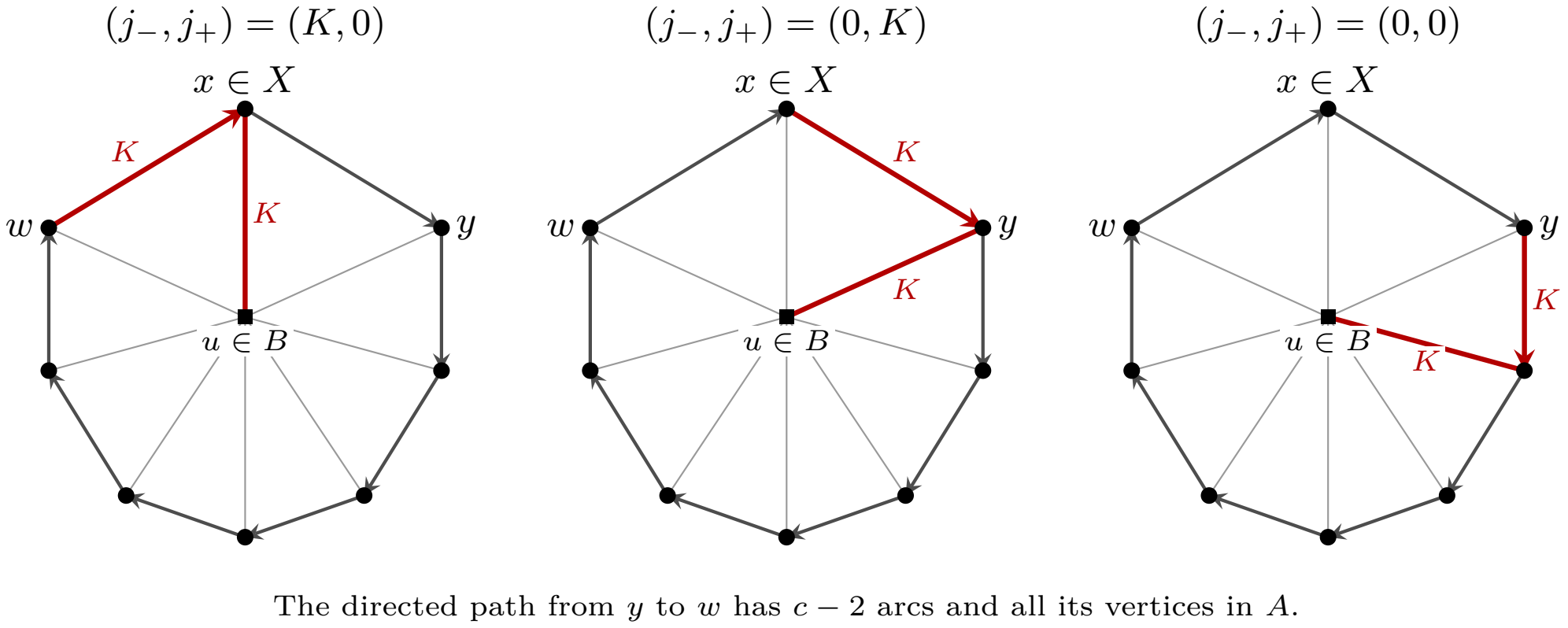

The degree bound on $\bigcup_iF_i$ implies that each endpoint
and each assigned hub occurs in at most $C_{\rm cov}\tau n$ pairs.
Let $f_X(v)$ count the previous choices of $v\in A$ as an
internal path vertex in this construction, and set
$L_X(v):=f_X(v)+f_X(\pi^{-1}(v))$.
We choose $v$ only while $L_X(v),L_X(\pi(v))<\sqrt\tau n$.
Since $s_x^{\rm rem}\le2\tau a\le4\epsilon\tau n$, there are at most $4c\epsilon\tau n^2$
internal vertex choices, so at most $16c\epsilon\sqrt\tau n\le\sqrt\tau n$ vertices are
excluded by this limit.
Each pair contributes at most $c$ arcs and spokes at any one of its two endpoints or its
hub, and each use of an internal rim vertex contributes at most three there. As in
Step~2, a physical edge at $v\in A$ is the image of an arc or spoke at $v$ or at
$\pi^{-1}(v)$. Consider the typed rim arcs of the factors fixed for the selected graphs $F_z$, the
endpoint spokes $y_uu$ and $w_uu$, of types $j_+(u)$ and $0$, given by the bijections
fixed for the selected graphs $F_x$, the arcs and spokes of $F_{\rm cov}[A\cup B]$, and
the arcs and spokes used so far inside $A\cup B$ in Step~4. The physical edges of the first two kinds
form $\bigcup_iF_i$. Each $v\in A$ is an auxiliary endpoint of at most four arcs and
spokes of the first two kinds for each of the at most $81\tau n$ roots $i$ with
$v\in S_i'$.
Thus these arcs and spokes form a typed graph with $\Delta_*$ at most
$C_{\rm cov}\sqrt\tau n$.
We avoid all previously used physical edges and all reserved endpoint spokes
other than the two reserved for the current pair.
Each new path vertex needs arcs or spokes to at most three vertices already in its
wheel, so the edge exclusions and the usage limit together remove at most
$4C_{\rm cov}\sqrt\tau n$ candidates. Separation from the rim vertices already fixed for
this wheel excludes at most $\Lambda_{\rm sep}$ more. By the hierarchy and
$a\ge\epsilon n/3$, we have $4C_{\rm cov}\sqrt\tau n+\Lambda_{\rm sep}\le\beta_0a/2$, so
all paths can be completed.

Let $F_Z$ be the union of the wheels obtained from the factors at $Z$, and $F_X$ the
union of the wheels completed from the endpoint assignments at $X$. Let
$F_U:=F_{\rm ap}\cup F_{\rm cov}\cup F_Z\cup F_X$. These four graphs have pairwise
disjoint physical edge sets.
The wheels at hubs in $Z$ cover $H_{\rm rem}[A,Z]$.
The endpoint assignments and their completed paths cover
$G_{\rm rem}[X,A]\cup H_{\rm rem}[X,B]$.
Since $F_{\rm ap}$ uses no arc or spoke inside $A\cup B$, we have
$\Delta_*(F_U[A\cup B])\le\gamma_{\rm cov}n+C_{\rm cov}\sqrt\tau n\le\nu n\le\nu N$.
Together with \eqref{eq:completion:marked-boundary-remainder},
this proves \eqref{eq:completion:active-output:marked}.
\end{proof}

\begin{localclaim}\label{clm:protected:restore:marked}
Every typed rim arc or spoke of $\mathcal R$ with an auxiliary endpoint
outside $I\cup J$ belongs to $E(F_E)\cup E(F_D)\cup E(F_U)$.
The remainder $\mathcal R':=(\mathcal R-F_E-F_D-F_U)[I\cup J]$
is marked $c$-wheel-divisible and satisfies $\mathcal R'[T\cup W]=\mathcal R[T\cup W]$.
The typed rim arcs and spokes used inside $I\cup J$ form a graph with
$\Delta_*$ at most $\gamma m$. Those among them with an auxiliary endpoint
in $T\cup W$ form a graph with $\Delta_*$ at most $\sigma m$, as in
\eqref{eq:family:protected-output:marked}. More precisely, with
$E_{\rm del}=\operatorname{star}(E(D);T\cup W)$,
\begin{equation}
 E(\mathcal R[I\cup J]-\mathcal R')
 =E_{\rm del}\mathbin{\dot\cup} E(F_U[I'\cup J']).
 \label{eq:completion:one-level-remainder:marked}
\end{equation}
\end{localclaim}

Figure~\ref{fig:cover-down:inner-edge-use} also shows where the
used edges lie inside $I\cup J$ in the marked case, with
the rim-arc endpoints interpreted as auxiliary endpoints.

\begin{proof}
The packings avoid $\mathcal K\subseteq\mathcal R[I\cup J]$.
By Claim~\ref{clm:protected:deep:marked}, $F_D$ covers every rim arc
and spoke of $\mathcal Q_0$ incident with $T\cup W$. By
Claim~\ref{clm:protected:active:marked}, $F_U$ covers every rim arc
of $\mathcal Q'$ with an auxiliary endpoint outside $I'\cup J'$
and every spoke of $\mathcal Q'$ with an endpoint outside $I'\cup J'$.
All unused arcs and spokes therefore lie in $\mathcal R[I\cup J]$.
Removing the marked $c$-wheels preserves marked $c$-wheel divisibility,
and the subsequent restriction to $I\cup J$ discards only isolated vertices.
Within $I\cup J$, $F_E$ uses exactly $E_{\rm del}$, $F_D$ uses no edge,
and $F_U$ uses exactly $F_U[I'\cup J']$.
This proves \eqref{eq:completion:one-level-remainder:marked}.
The same identity gives
$\Delta_*(\mathcal R[I\cup J]-\mathcal R')
\le C_{\rm cov}\xi m+\nu N\le(C_{\rm cov}\xi+2\nu/\epsilon)m\le\gamma m/50<\gamma m$,
since $m\ge\epsilon N/2$, $C_{\rm cov}\xi\le\gamma/100$ and
$\nu=\gamma\epsilon/200$.
Among the edges of $\mathcal R[I\cup J]-\mathcal R'$, those
incident with $T\cup W$ are exactly $E_{\rm del}$, with
$\Delta_*(E_{\rm del})\le C_{\rm cov}\xi m\le\sigma m$.
Finally, $D[T\cup W]=\varnothing$ gives $\mathcal R[T\cup W]\subseteq\mathcal K$, which
no packing uses, so $\mathcal R'[T\cup W]=\mathcal R[T\cup W]$.
\end{proof}
Let $\mathcal P$ be the union of $\mathcal P_E$, $\mathcal P_D$ and the packing of
Claim~\ref{clm:protected:active:marked}. By
Claim~\ref{clm:protected:restore:marked}, $\mathcal P$ and $\mathcal R'$ are
as required in the lemma.
\end{proof}

\section{Sampling estimates used in completion}
\label{subsec:completion:reference-estimates}
This section proves sampling estimates for counts and sums specified before sampling, in
the random completion subgraphs of Section~\ref{sec:four:completion-samples}.
We first give concentration bounds for neighborhood counts, and then the degree,
neighborhood, cut, configuration and potential-load estimates for the ordinary and the
marked random completion subgraphs. Section~\ref{sec:completion:proof}
uses them in the proofs of
Lemmas~\ref{lem:completion:ordinary-near:balance}--\ref{lem:completion:ordinary-near:packing}
and~\ref{lem:completion:marked-near:balance}--\ref{lem:completion:marked-near:packing}
and of the lemmas on the terminal absorbers
(Lemmas~\ref{lem:completion:ordinary-absorbers} and~\ref{lem:completion:marked-absorbers}), and the proofs of
Lemmas~\ref{lem:completion:marked-reference}
and~\ref{lem:completion:marked-reference-configurations} use
Lemma~\ref{lem:pr:marked-realisation}.

\subsection{Concentration of neighborhood intersections}
We first prove concentration bounds for neighborhood counts in the ordinary and in the
marked random completion subgraph (Lemmas~\ref{lem:pr:rt1-realisation}
and~\ref{lem:pr:marked-realisation}).
Section~\ref{sec:completion:proof} uses them for the neighborhood estimates of
Lemmas~\ref{lem:completion:ordinary-near:nbhd}
and~\ref{lem:completion:marked-near:nbhd}, for the degree counts behind the balance
estimates and for the neighborhoods of the absorbers.
Before sampling, we specify a finite list of counts. For each count
we fix the set of rim vertices or hubs in which to count neighbors,
the roots, and the required neighborhood conditions. A union bound gives
the deviation bounds for the entire list, so an entry of the list may be chosen
after sampling.

\paragraph{Ordinary neighborhood counts.}
Let $(R,H)$ be the ordinary random completion subgraph on $(P,V,U,\pi)$ with parameters
$\varrho,s,d,(a_u),(b_u)$ (Definition~\ref{def:ordinary-local-reference}), and set
$q:=\varrho s$ and $P_{\rm el}:=P-E(F_{\pi,\le3d})$. Thus $R\subseteq P_{\rm el}$, and
each edge of $P_{\rm el}$ lies in $R$ independently with probability $q$.
For $\varnothing\ne A\subseteq V$, $S\subseteq V$ and $J\subseteq U$, let
\begin{equation}
 N_V^{\rm ord}(A;S,J):=A\cap N_R(S)\cap N_H(J),\qquad
 \mu_V^{\rm ord}(A;S,J):=q^{|S|}s^{|J|}|A\cap N_{P_{\rm el}}(S)|.
\label{eq:cn:ordinary-row-count}
\end{equation}
For $\varnothing\ne B\subseteq U$ and a $(3d,\pi)$-separated set $S\subseteq V$, let
\begin{equation}
 N_U^{\rm ord}(B;S):=B\cap N_H(S),\qquad
 \mu_U^{\rm ord}(B;S):=s^{|S|}|B|.
 \label{eq:cn:ordinary-index-count}
\end{equation}
An empty intersection is the ambient vertex set, as for neighborhoods, and every
zeroth power is one.

\begin{lemma}
\label{lem:pr:rt1-realisation}
Let $h\ge0$ and $d\ge2$ be integers. There is $c_{h,d}>0$ such that
the following holds for every $\varepsilon>0$. Let $(R,H)$ be an ordinary random completion subgraph
on $(P,V,U,\pi)$ with parameters $\varrho,s,d,(a_u),(b_u)$.

Before sampling, fix a finite list indexed by $\mathcal I$. An entry $i$
of the first kind specifies $\varnothing\ne A_i\subseteq V$, $S_i\subseteq V$
and $J_i\subseteq U$ in \eqref{eq:cn:ordinary-row-count}, with
$|S_i|+|J_i|\le h$. An entry of the second kind specifies
$\varnothing\ne B_i\subseteq U$ and a $(3d,\pi)$-separated set $S_i\subseteq V$ of size at
most $h$, for~\eqref{eq:cn:ordinary-index-count}.
Write $N_i$ for the size of the indicated set.
In the first case let $\mu_i:=\mu_V^{\rm ord}(A_i;S_i,J_i)$ and $a_i:=|A_i|$,
and in the second let $\mu_i:=\mu_U^{\rm ord}(B_i;S_i)$ and $a_i:=|B_i|$. Then
\begin{equation*}
 \mathbb E N_i=\mu_i\quad(i\in\mathcal I),\qquad
 \Pr\bigl(\exists i\in\mathcal I:
 |N_i-\mu_i|>\varepsilon a_i\bigr)
 \le\sum_{i\in\mathcal I}2e^{-c_{h,d}\varepsilon^2a_i}.
\end{equation*}
\end{lemma}
\begin{proof}
We use the independent rim-edge indicators $(\ind_{\{e\in E(R)\}})_{e\in E(P_{\rm el})}$ and the variables $A_{u,a},G_{u,a},B_{u,x}$ determining the spoke assignments.
For $z\in A_i\cap N_{P_{\rm el}}(S_i)$, membership in $N_V^{\rm ord}(A_i;S_i,J_i)$ requires
$zx\in E(R)$ for all $x\in S_i$ and $zu\in E(H)$ for all $u\in J_i$.
The former events concern distinct edges of $P_{\rm el}$ and the latter distinct hubs.
By Definition~\ref{def:ordinary-local-reference} and Lemma~\ref{lem:interval:raw-law},
they are independent, with probabilities $q$ and $s$. So their joint probability is
$q^{|S_i|}s^{|J_i|}$, as in $\mu_i$. For $|N_U^{\rm ord}(B_i;S_i)|$, fix $u\in B_i$.
As $S_i$ is $(3d,\pi)$-separated, Lemma~\ref{lem:interval:raw-law} shows that
the values $(\sigma_{\mathcal X}(xu))_{x\in S_i}$ are jointly independent.
They all equal $\mathrm o_1$ with probability $s^{|S_i|}$, giving $\mathbb E N_i=\mu_i$.

Both counts are sums of membership indicators,
\begin{equation*}
 |N_V^{\rm ord}(A_i;S_i,J_i)|=\sum_{z\in A_i}\ind_{\{z\in N_V^{\rm ord}(A_i;S_i,J_i)\}},\qquad
 |N_U^{\rm ord}(B_i;S_i)|=\sum_{u\in B_i}\ind_{\{u\in N_U^{\rm ord}(B_i;S_i)\}}.
\end{equation*}
In the first sum, changing one of $A_{u,a},G_{u,a},B_{u,x}$
can affect only the summands for the at most $3d+1$ vertices $z$ at which
$\sigma_{\mathcal X}(zu)$ changes (Lemma~\ref{lem:interval:raw-law}). Changing $\ind_{\{e\in E(R)\}}$ can
affect only summands indexed by endpoints of $e$.
In the second sum, the summand for $u$ depends only on the activation,
start-color and label-color variables at $u$. By Lemma~\ref{lem:interval:raw-law}, each
value $\sigma_{\mathcal X}(xu)$ is determined by at most $4d+3$ of these variables. So a
summand of the first sum uses at most $|S_i|$ rim indicators and $(4d+3)|J_i|$ further
variables, and a summand of the second uses at most $(4d+3)|S_i|$ variables. Set
$K_{h,d}:=(4d+3)(h+1)$. Then at most $K_{h,d}a_i$ coordinates affect $N_i$,
and changing any one of them changes the count by at most $3d+1\le K_{h,d}$.
If there are no such coordinates, the count is constant. Otherwise
McDiarmid's bounded-differences inequality (Theorem~\ref{thm:prelim:bounded-differences}) gives
failure probability at most $2\exp(-2\varepsilon^2a_i/K_{h,d}^3)$. Setting
$c_{h,d}:=2/K_{h,d}^3$ and summing over $i$
gives the stated bound.
\end{proof}

\paragraph{Marked neighborhood counts.}
Let $\mathcal B=(R^0,R^K,H^0,H^K)$ be the marked random completion subgraph on $(P,V,U,\pi)$ with
parameters $c,\varrho,s,d,(a_u),(b_u)$ (Definition~\ref{def:completion:marked-sample}), and
let $p$, $p_K$ and $t$ be as in \eqref{eq:family:marked-probabilities}.
Recall from \eqref{eq:endpoints:potential-rims} that
$\overline R^0$ and $\overline R^K$ consist of the arcs $x\to y$ on $V$ with
$\operatorname{dist}_\pi(x,y)>3d$ and, respectively, $xy\in E(P)$ and $x\pi(y)\in E(P)$.
Thus $R^0\subseteq\overline R^0$ and $R^K\subseteq\overline R^K$, and each arc of
$\overline R^0$ or $\overline R^K$ lies in $R^0$ or $R^K$ with probability $p$ or $p_K$,
respectively.

Let $\varnothing\ne A\subseteq V$. For $\tau\in\{0,K\}$ and
$\xi\in\{+,-\}$, fix sets $S_\tau^{\xi}\subseteq V$, the roots of neighborhoods in
$R^\tau$, and fix disjoint sets $J_0,J_K\subseteq U$.
We collect these sets in the neighborhood pattern
$\mathfrak p:=((S_\tau^{\xi})_{\tau,\xi},J_0,J_K)$ and set
$k_\tau:=|S_\tau^+|+|S_\tau^-|$.
Let $A^\circ(\mathfrak p)$ consist of the vertices $z\in A$ such that
$z\in N^{\xi}_{\overline R^\tau}(x)$ for all $\tau,\xi$ and $x\in S_\tau^{\xi}$, and such that
the $k_0+k_K$ arcs of $\overline R^0$ and $\overline R^K$ given by these conditions have
pairwise distinct physical edges. We define
\begin{equation}
\begin{aligned}
 N_V^{\rm mark}(A;\mathfrak p)&:=
 A^\circ(\mathfrak p)\cap\bigcap_{\tau,\xi}\,
 \bigcap_{x\in S_\tau^{\xi}}N_{R^\tau}^{\xi}(x)
 \cap N_{H^0}(J_0)\cap N_{H^K}(J_K),\\
 \mu_V^{\rm mark}(A;\mathfrak p)&:=
 p^{k_0}p_K^{k_K}s^{|J_0|}t^{|J_K|}\,|A^\circ(\mathfrak p)|.
\end{aligned}
\label{eq:cn:marked-row-count}
\end{equation}
The set $A^\circ(\mathfrak p)$ can be empty. For example, if
$x\in S_0^-$ and $\pi^{-1}(x)\in S_K^-$, then for every $z$ satisfying the neighborhood
conditions the arcs $z\to x$ of type $0$ and $z\to\pi^{-1}(x)$ of type $K$ have the same
physical edge $\{z,x\}$.
For $\varnothing\ne B\subseteq U$ and disjoint sets $S_0,S_K\subseteq V$
whose union is $(3d,\pi)$-separated, we define
\begin{equation}
N_U^{\rm mark}(B;S_0,S_K):=B\cap N_{H^0}(S_0)\cap N_{H^K}(S_K),\qquad
\mu_U^{\rm mark}(B;S_0,S_K):=s^{|S_0|}t^{|S_K|}|B|.
\label{eq:cn:marked-index-count}
\end{equation}
Empty intersections and zeroth powers
have the same conventions as for ordinary counts.

\Needspace{4\baselineskip}
\begin{lemma}
\label{lem:pr:marked-realisation}
Let $h\ge0$ and $d\ge2$ be integers. There is $c_{h,d}>0$ such that
the following holds for every $\varepsilon>0$. Let $\mathcal B$ be a marked random completion subgraph
on $(P,V,U,\pi)$ with parameters $c,\varrho,s,d,(a_u),(b_u)$.

Before sampling, fix a finite list indexed by $\mathcal I$. An entry $i$
of the first kind specifies $\varnothing\ne A_i\subseteq V$ and a pattern
$\mathfrak p_i=((S_\tau^{\xi})_{\tau,\xi},J_0,J_K)$ in \eqref{eq:cn:marked-row-count}, with
$\sum_{\tau,\xi}|S_\tau^{\xi}|+|J_0|+|J_K|\le h$. An entry of the second kind specifies
$\varnothing\ne B_i\subseteq U$ and disjoint sets $S_0,S_K\subseteq V$ whose union is
$(3d,\pi)$-separated and has size at most $h$, for~\eqref{eq:cn:marked-index-count}.
Write $N_i$ for the size of the indicated set.
In the first case let $\mu_i:=\mu_V^{\rm mark}(A_i;\mathfrak p_i)$ and $a_i:=|A_i|$,
and in the second let $\mu_i:=\mu_U^{\rm mark}(B_i;S_0,S_K)$ and $a_i:=|B_i|$. Then
\begin{equation*}
 \mathbb E N_i=\mu_i\quad(i\in\mathcal I),\qquad
 \Pr\bigl(\exists i\in\mathcal I:
 |N_i-\mu_i|>\varepsilon a_i\bigr)
 \le\sum_{i\in\mathcal I}2e^{-c_{h,d}\varepsilon^2a_i}.
\end{equation*}
\end{lemma}
\begin{proof}
As in the proof of Lemma~\ref{lem:pr:rt1-realisation}, we compute the means by independence
and then apply McDiarmid's inequality (Theorem~\ref{thm:prelim:bounded-differences}) to each count.
The independent variables in this proof are the activation variables $A_{u,a}$,
the start-color variables $G_{u,a}$, the label-color variables $B_{u,x}$ and
the physical-edge states $(C_e)_{e\in E(P)}$.
Consider first $N_i=|N_V^{\rm mark}(A_i;\mathfrak p_i)|$, and let $z\in A_i^\circ(\mathfrak p_i)$.
For each root $x\in S_\tau^{\xi}$, the corresponding arc of $\overline R^\tau$ at $z$ lies in
$R^\tau$ exactly when its physical edge receives the state of this arc, an event of
probability $p$ for $\tau=0$ and $p_K$ for $\tau=K$
(Definition~\ref{def:completion:marked-sample}). These events concern distinct physical
edges, so they are independent. At the hubs we require
$zu\in E(H^0)$ for $u\in J_0$ and $zu\in E(H^K)$ for $u\in J_K$. Since $J_0,J_K$ are
disjoint, these events concern distinct hubs. By
Lemma~\ref{lem:interval:raw-law}, they are independent and
have probabilities $s$ and $t$, respectively. They are also independent of the rim
events, as the states $(C_e)$ are independent of the variables $A_{u,a},G_{u,a},B_{u,x}$.
Multiplying the probabilities of the rim and hub events and summing over $z$ gives
$\mathbb E N_i=\mu_i$.
For $N_i=|N_U^{\rm mark}(B_i;S_0,S_K)|$ and $u\in B_i$, the values
$(\sigma_{\mathcal X}(xu))_{x\in S_0\cup S_K}$ are jointly independent by
Lemma~\ref{lem:interval:raw-law}, as $S_0\cup S_K$ is $(3d,\pi)$-separated.
So $u$ is counted with probability $s^{|S_0|}t^{|S_K|}$, and
summing over $u$ gives $\mathbb E N_i=\mu_i$.

Set $K_{h,d}:=(4d+3)(h+1)$. Both counts are sums of membership indicators,
\begin{equation*}
 \begin{split}
 |N_V^{\rm mark}(A_i;\mathfrak p_i)|&=\sum_{z\in A_i^\circ(\mathfrak p_i)}\ind_{\{z\in N_V^{\rm mark}(A_i;\mathfrak p_i)\}},\\
 |N_U^{\rm mark}(B_i;S_0,S_K)|&=\sum_{u\in B_i}\ind_{\{u\in N_U^{\rm mark}(B_i;S_0,S_K)\}}.
 \end{split}
\end{equation*}
A summand of the first sum involves at most $h$
physical-edge states and spoke values in total, and a summand of
the second involves at most $h$ spoke values. By
Lemma~\ref{lem:interval:raw-law}, each spoke value $\sigma_{\mathcal X}(xu)$ is determined by
at most $4d+3$ variables at $u$, so each summand depends on at most $(4d+3)h\le K_{h,d}$
coordinates. In the first sum, changing any one of $A_{u,a},G_{u,a},B_{u,x}$
can affect the summands for at most $3d+1$ vertices $z$.
The state of a physical edge $\{x,y\}$ realizes at most one of the arcs
$(x\to y,0)$, $(y\to x,0)$,
$(x\to\pi^{-1}(y),K)$ and $(y\to\pi^{-1}(x),K)$.
Thus changing $C_{\{x,y\}}$ affects only the summands for
$z\in\{x,y,\pi^{-1}(x),\pi^{-1}(y)\}$.
In the second sum, the summand for $u$ depends only on
$A_{u,a},G_{u,a},B_{u,x}$ at that hub, so each of these variables affects at most one summand.
So each coordinate affects at most $\max\{3d+1,4\}\le K_{h,d}$ summands.
As $A_i^\circ(\mathfrak p_i)\subseteq A_i$, the sum for $N_i$ has at most $a_i$ summands.
Hence at most $K_{h,d}a_i$ independent
coordinates affect $N_i$, each with change bound at most $K_{h,d}$.
If $N_i$ is constant, it equals $\mu_i$. Otherwise McDiarmid's
bounded-differences inequality
(Theorem~\ref{thm:prelim:bounded-differences}) gives failure
probability at most $2\exp(-2\varepsilon^2a_i/K_{h,d}^3)$.
A union bound proves the assertion with $c_{h,d}:=2/K_{h,d}^3$.
\end{proof}

\subsection{Ordinary sampling estimates}
The next two lemmas give estimates for the ordinary random completion subgraph $(R_0,H_0)$
used in Proposition~\ref{prop:completion:ordinary-construction}.
Lemma~\ref{lem:completion:ordinary-reference} estimates the spoke degrees, the potential
wheel loads $\widehat L_e$ of the fixed weighting $w_0$ in \eqref{eq:family:OF.A12},
and the configuration counts $\widehat I_{xy}$ and $\widehat T_{v,u,u'}$ of
\eqref{eq:loads:ordinary-potential-isolators}
and~\eqref{eq:loads:ordinary-potential-transfers}. The weight correction of
Theorem~\ref{thm:pr:ordinary-wheel-weights} needs lower bounds on these counts.
Lemma~\ref{lem:completion:ordinary-reference-cuts}
supplies the large-cut bounds needed for the divisibility corrections
on the packing pair and on the pair $(I,J)$ of Lemma~\ref{lem:completion:ordinary-near:balance}.

We use the graph $F_{\pi,\le3d}$, whose edges join distinct
vertices at $\pi$-distance at most $3d$. The coefficient bounds for the
loads, counts and cuts are uniform in $d$, while the order thresholds may
depend on $d$. For $r=3$, the hypothesis
$\vartheta\ge\delta_{C_3}$ of Lemma~\ref{lem:completion:ordinary-reference} gives
$\vartheta\ge3/4$ by Proposition~\ref{prop:four:lower}.
This degree bound supplies adjacent pairs in the common neighborhoods used to transfer spoke load.

\Needspace{4\baselineskip}

\paragraph{Spoke probabilities and independence in the ordinary random completion subgraph.}
For an ordinary random completion subgraph $(R_0,H_0)$ on $(P,V,U,\pi)$,
let $n:=|V|$.
Lemma~\ref{lem:interval:raw-law} and Definition~\ref{def:ordinary-local-reference} give
the following facts.
\begin{enumerate}[label=\textup{(S\arabic*)}]
\item\label{item:ordinary-law:S1} The vectors $(\sigma_{\mathcal X}(xu))_{x\in V}$ for distinct $u\in U$ are mutually independent and are independent of the Bernoulli trials that sample rim edges from $P$.
\item\label{item:ordinary-law:S2} For every $v\in V$ and $u\in U$,
$\Pr(vu\in E(H_0))=s$. For fixed $u$ and any $(3d,\pi)$-separated set $S\subseteq V$,
the values $(\sigma_{\mathcal X}(xu))_{x\in S}$ are jointly independent.
\end{enumerate}

\paragraph{From cycle weights to wheel weights.}
Let $r\ge3$, $\vartheta\ge\max\{1/2,\delta_{C_r}\}$ and $\alpha>0$. Fix $B_P>1$
depending only on $r,\vartheta,\alpha$ and at least the constant $B_\lambda$ of
Theorem~\ref{thm:four:dense-spread} with $r$ playing the role of $\ell$.
Let $P$ be a graph on $V$, $|V|=n$, with $\delta(P)\ge(\vartheta+\alpha)n$, where $n$ is
at least the threshold of that theorem. As $\vartheta\ge\delta_{C_r}$, the theorem
supplies a fractional $C_r$-decomposition $\lambda:\mathcal C_r(P)\to\mathbb R_{\ge0}$ of
$P$, chosen as a function of $P$ alone, with
\begingroup\displaywidowpenalty=10000
\begin{equation}
 \sum_{C\ni e}\lambda(C)=1,
 \quad B_P^{-1}n^{2-r}\le\lambda(C)\le B_Pn^{2-r},
 \quad \sum_{C\ni v}\lambda(C)=\frac{d_P(v)}2,
 \label{eq:family:OF.A11}
\end{equation}\endgroup
for every $e\in E(P)$, $C\in\mathcal C_r(P)$ and $v\in V$. The vertex identity follows
from the edge identity by double counting.
For a graph $F$ on $V$, a disjoint set $U$ of size $M>0$,
and $q,s>0$, let $\mathcal W_r(P;F)$ be as in
Section~\ref{gls:potential-ordinary-wheel-loads-and-configuration-counts}, that is,
\begin{equation*}
 \mathcal W_r(P;F)=\{W(C,u):C\in\mathcal C_r(P),\ u\in U,\
                            V(C)\text{ is independent in }F\}.
\end{equation*}
We define $w_0:\mathcal W_r(P;F)\to\mathbb R_{>0}$ by
\begin{equation}
 w_0(W(C,u))
 :=\frac{\lambda(C)}{M q^{r-1}s^r}.
 \label{eq:family:OF.A12}
\end{equation}
For an ordinary extended graph $(R,H)$, we recall the three sums in
\eqref{eq:loads:ordinary-potential-seed}--\eqref{eq:loads:ordinary-potential-transfers}.
The sum $\widehat L_e(R,H;w_0)$ gives weight $w_0(W)$ to
each wheel of $\mathcal W_r(P;F)$ containing $e$ whose other edges lie in $(R,H)$.
The quantity $\widehat I_{xy}(R,H)$ is $n^{1-k}$ times the number
of pairs $(u,S)$ with $S\in\mathcal S_P(xy)$,
$E(P[S])\setminus\{xy\}\subseteq E(R)$ and $S\subseteq N_H(u)$.
Here $S$ is a $k$-set containing $x,y$ that is independent in $F$
and satisfies $\delta(P[S])\ge(\vartheta+\alpha/4)k$.
Finally, $\widehat T_{v,u,u'}(R,H)$ is $n^{-r^2}$ times the number
of labeled configurations consisting of an $r$-cycle $C$ with a specified
starting vertex and direction of traversal and, for each $x\in V(C)$,
an $(r-1)$-vertex path $P_x$, listed from one end to the other, such that $vP_xv$ and $xP_xx$ are both $r$-cycles.
The $r^2$ free vertices are distinct and avoid $v$. Together
with $v$ they form an independent set in $F$. Each free vertex is adjacent in $H$ to
both hubs. All required rim edges lie in $R$.
This last count does not require $vu$ or $vu'$ to belong to $E(H)$.

\Needspace{8\baselineskip}
\begin{lemma}
\label{lem:completion:ordinary-reference}
Let $r\ge3$, $\vartheta\ge\max\{1/2,\delta_{C_r}\}$, and
$\alpha,\omega_*,p_*>0$ be fixed.

There are an integer
$k\ge\max\{r+2,m_0(r,\alpha/4)\}$ and constants $\beta>0$ and $B_{\omega}>1$, depending only
on $r,\vartheta,\alpha,\omega_*,p_*$, where $m_0$ is from
Lemma~\ref{lem:four:edge-isolator}, with the following property.
Let $0<\eta_*\le1$ and
\begin{equation*}
 0<\varepsilon_0\ll\eta_*,1/r,\vartheta,\alpha,
 \omega_*,p_*,1/k,\beta,1/B_{\omega},1.
\end{equation*}
For every integer $d\ge2$, there is $n_0\in\mathbb N$ such that the
following holds for $n\ge n_0$. Let $P$ be a graph on $V$, let $U$ be disjoint
from $V$, and let $|V|=n$, $|U|=M$.
Let $(R_0,H_0)$ be an ordinary random completion subgraph on $(P,V,U,\pi)$
with parameters $\varrho,s,d,(a_u),(b_u)$.
Let $P_{\rm el}:=P-E(F_{\pi,\le3d})$,
$q:=\varrho s$ and $D_0:=\frac{2M}{\varrho}$, and let the three
sums above be defined with $F_{\pi,\le3d}$ playing the role of $F$, so that their wheel
family is $\mathcal W_r(P;F_{\pi,\le3d})$. Assume
$M\ge\omega_*n$, $q,s\ge p_*$,
$\delta(P)\ge(\vartheta+\alpha)n$ and $d_P(v)=D_0\pm\varepsilon_0 n$ for all $v\in V$.
Before sampling, fix a fractional $C_r$-decomposition $\lambda$ of $P$
satisfying \eqref{eq:family:OF.A11}, chosen as a function of $P$ alone.
For $W(C,u)\in\mathcal W_r(P;F_{\pi,\le3d})$, take
$w_0(W(C,u)):=\lambda(C)/(M q^{r-1}s^r)$ as in \eqref{eq:family:OF.A12}.
Then $B_{\omega}^{-1}n^{1-r}\le w_0(W)\le B_{\omega}n^{1-r}$ for every
$W\in\mathcal W_r(P;F_{\pi,\le3d})$.

Let $\mathcal E_{\rm ord,full}$ be the event that
$d_{H_0}(v)\ge\beta n$ for every $v\in V$ and
\begin{equation*}
\begin{aligned}
	\widehat L_e(R_0,H_0;w_0)&=1\pm \eta_* &&(e\in E(P_{\rm el})\mathbin{\dot\cup}(V\times U)),\\
	\widehat I_{xy}(R_0,H_0)&\ge\beta &&(xy\in E(P_{\rm el})),\\
	\widehat T_{v,u,u'}(R_0,H_0)&\ge\beta &&(v\in V,\ u,u'\in U,\ u\ne u').
\end{aligned}
\end{equation*}
Then
\begin{equation}\label{eq:prob:lem:reference:ordinary-numerical}
	\Pr(\mathcal E_{\rm ord,full}^c)\le n^{-20}.
\end{equation}
\end{lemma}

\paragraph{Independent random variables for the ordinary random completion subgraph.}
The variables in the raw interval sample of
Definition~\ref{def:four:local-interval-law} give the following bound,
used in the concentration arguments for
Lemma~\ref{lem:completion:ordinary-reference}.
\begin{enumerate}[label=\textup{(S\arabic*)},start=3]
\item\label{item:ordinary-law:S3} For each hub $u$, the spoke assignments
$(\sigma_{\mathcal X}(xu))_{x\in V}$ are determined by the
independent finite-valued variables $A_{u,a},G_{u,a},B_{u,a}$,
$a\in V$, at most $3n$ variables in total. At $xu$, $\sigma_{\mathcal X}(xu)$ depends only
on $A_{u,\pi^i(x)}$ for $-2d\le i\le d$, on $G_{u,\pi^i(x)}$ for $-d\le i\le0$,
and on $B_{u,x}$. Changing one $A_{u,a}$, $G_{u,a}$ or $B_{u,a}$ can change
$\sigma_{\mathcal X}(xu)$ for at most $3d+1$, $d+1$ or one vertex $x$, respectively.
Thus $K_d:=4d+3$ bounds both the number of input variables determining $\sigma_{\mathcal X}(xu)$
and the number of vertices $x$ affected by changing one input variable at $u$.
\end{enumerate}

\begin{proof}[Proof of Lemma~\ref{lem:completion:ordinary-reference}]
We prove the estimates in turn for the potential wheel loads, the spoke degrees, the
counts $\widehat I_e$ and the counts $\widehat T_{v,u,u'}$. For each of the two counts we
bound the number of configurations in $P$ and then the expectation from below, and apply
McDiarmid's inequality (Theorem~\ref{thm:prelim:bounded-differences}) over the rim-edge indicators and the spoke variables.
Let $k\ge\max\{r+2,m_0(r,\alpha/4)\}$ be an integer with $1/k\ll\alpha,1/r$, and set
\begin{equation*}
\begin{gathered}
  c_1:=\frac1{2(k-2)!},\quad
 c_2:=\frac{c_1\omega_*p_*^{k+\binom k2-1}}2,\quad
 c_3:=\frac{\alpha^{r^2}p_*^{3r^2+3r}}2,\\
 \beta:=\min\{p_*\omega_*/2,\,c_2,\,c_3\},\qquad
 B_{\omega}:=B_P\max\{1,(\omega_*p_*^{2r-1})^{-1}\}.
\end{gathered}
\end{equation*}
These depend only on $r,\vartheta,\alpha,\omega_*,p_*$. Set $L:=6d$, so that
$\Delta(F_{\pi,\le3d})\le L$. We use the sampling properties
\ref{item:ordinary-law:S1}--\ref{item:ordinary-law:S3} and $K_d$ from
\ref{item:ordinary-law:S3}.

\paragraph{Potential wheel loads.}
As $\vartheta\ge1/2$ and $\varepsilon_0\le\alpha$, the degree hypotheses give $n/2\le D_0<2n$.
As $\varrho\le1$ and $s\le1/100$ (Definition~\ref{def:ordinary-local-reference}), also
$M=\varrho D_0/2<n$ and $q\le s\le1$.
Equations~\eqref{eq:family:OF.A11} and~\eqref{eq:family:OF.A12}, $\omega_*n\le M\le n$
and $q,s\in[p_*,1]$ give the coefficient bounds.
For $e\in E(P_{\rm el})\mathbin{\dot\cup}(V\times U)$, set
$Z_e:=\widehat L_e(R_0,H_0;w_0)$.
For each wheel of $\mathcal W_r(P;F_{\pi,\le3d})$ through the root, we compute the probability
that all its other required edges are present without conditioning on
the presence of the root rim edge or spoke. By \ref{item:ordinary-law:S1}
and \ref{item:ordinary-law:S2}, this probability is $q^{r-1}s^r$
for a rim root $e$ and $q^rs^{r-1}$ for a spoke root $vu$.

The cycles containing a forbidden
pair number $O_r(Ln^{r-3})$ through a fixed
$e\in E(P_{\rm el})$, and $O_r(Ln^{r-2})$ through a fixed vertex.
The bound $\lambda(C)\le B_Pn^{2-r}$ makes their total weights
$O(L/n)$ and $O(L)$, respectively, also for $r=3$.
Thus \eqref{eq:family:OF.A11} gives $\mathbb EZ_e=1+O(L/n)$
for rim roots, and
\begin{equation}
 \mathbb EZ_{vu}=\frac{q\,d_P(v)}{2Ms}+O(L/n)
 =\frac{d_P(v)}{D_0}+O(L/n)=1\pm\bigl(2\varepsilon_0+O(L/n)\bigr),
 \label{eq:family:OF.A15}
\end{equation}
as $D_0\ge n/2$.

For each additional rim edge or spoke, we bound the sum of
$w_0(W)$ over the wheels of $\mathcal W_r(P;F_{\pi,\le3d})$ containing it and the prescribed root.
For a spoke root $vu$, this sum is $O(1/n)$ for each of the $O(n)$
other spokes at $u$ and rim edges incident with $v$, and $O(1/n^2)$
for every other rim edge or spoke. For a rim root $xy$, it is
$O(1/n)$ for each additional rim edge incident with $x$ or $y$
and each spoke at $x$ or $y$, and $O(1/n^2)$ for every other rim
edge or spoke. These bounds follow by fixing one or two further
vertices, with constants independent of $d$.
Lemma~\ref{lem:pr:wi-interactions}, with $n$ and $K_d$ playing the roles of $a$ and $B$,
therefore gives a sum of squared bounded-difference constants at most $C_B/n$, where
$C_B$ depends only on $r,B_\omega,d$.
McDiarmid's bounded-differences inequality (Theorem~\ref{thm:prelim:bounded-differences})
and a union bound over the $O(n^2)$ roots give
\begin{equation*}
 \Pr\bigl(\max_e|Z_e-\mathbb EZ_e|>n^{-1/8}\bigr)
 =O\bigl(n^2e^{-2n^{3/4}/C_B}\bigr).
\end{equation*}
If no deviation exceeds $n^{-1/8}$, the expectation for rim roots and
\eqref{eq:family:OF.A15} give
$\max_e|Z_e-1|\le2\varepsilon_0+O(L/n)+n^{-1/8}\le\eta_*$,
by the hierarchy and since $n$ is large. The maximum includes roots absent from
$(R_0,H_0)$.

\paragraph{Spoke degrees.}
For $v\in V$, the indicators $\ind_{\{vu\in E(H_0)\}}$, $u\in U$, are independent with mean
$s$, by \ref{item:ordinary-law:S1} and \ref{item:ordinary-law:S2}. So
$\mathbb Ed_{H_0}(v)=sM\ge p_*\omega_*n$, and Chernoff's inequality
(Lemma~\ref{lem:prelim:chernoff}) gives $d_{H_0}(v)\ge p_*\omega_*n/2\ge\beta n$ for all
$v\in V$, except with probability at most $n\exp(-p_*\omega_*n/8)$.

\paragraph{Dense sets for the rim correction.}
Fix $e=xy\in E(P_{\rm el})$. We first bound from below the size of the family
$\mathcal S_P(e)$ in \eqref{eq:loads:ordinary-potential-isolators}.
Choose a uniform $(k-2)$-subset of $V\setminus\{x,y\}$ and let $S$ be its union with $\{x,y\}$. As $\delta(P)\ge(\vartheta+\alpha)n$, the hypergeometric Chernoff bound
(Lemma~\ref{lem:prelim:chernoff}) gives probability
at least $3/4$ that $\delta(P[S])\ge(\vartheta+\alpha/4)k$.
The prescribed vertices $x,y$ and integer rounding change the
relevant degree expectations by $O(1)$. Summing the probabilities that a vertex belongs to $S$ and has degree below $(\vartheta+\alpha/4)k$ in $P[S]$ gives at most $k e^{-c_\alpha k}$, where $c_\alpha>0$ depends only on $\alpha$.
For a sampled vertex, the estimate is conditional on its inclusion
and is summed with its inclusion probability.
By the hierarchy, this sum is less than $1/4$.
Requiring $S$ to be independent in $F_{\pi,\le3d}$ excludes only
$O_k(Ln^{k-3})$ of the $\binom{n-2}{k-2}$ subsets, since $xy\notin E(F_{\pi,\le3d})$.
Hence $|\mathcal S_P(e)|\ge c_1n^{k-2}$ for large $n$.

Let $S\in\mathcal S_P(e)$ and $u\in U$. As $S$ is independent in $F_{\pi,\le3d}$, it is
$(3d,\pi)$-separated and all edges of $P[S]$ lie in $P_{\rm el}$. By
\ref{item:ordinary-law:S2}, the $k$ spokes $zu$, $z\in S$, all lie in $H_0$ with
probability $s^k$. The edges of $P[S]$ other than $e$ all lie in $R_0$ with probability at
least $q^{\binom k2-1}$, independently of the spokes by \ref{item:ordinary-law:S1}. As
$M\ge\omega_*n$ and $q,s\ge p_*$,
\begin{equation*}
 \mathbb E\widehat I_e(R_0,H_0)
 \ge n^{1-k}\cdot M\cdot c_1n^{k-2}\cdot p_*^{k+\binom k2-1}\ge2c_2.
\end{equation*}
Write $\chi_f:=\ind_{\{f\in E(R_0)\}}$. The sum $\widehat I_e(R_0,H_0)$ is a function of
the independent indicators $\chi_f$, $f\in E(P_{\rm el})\setminus\{e\}$, and of the
independent variables $A_{u,a},G_{u,a},B_{u,a}$ with $u\in U$ and $a\in V$. A set of
$\mathcal S_P(e)$ is determined by its $k-2$ vertices other than $x,y$. So changing
$\chi_f$ changes $\widehat I_e$ by at most $1/n$ for the at most $2n$ edges $f$ meeting
$\{x,y\}$, and by at most $1/n^2$ for all other edges, as $M\le n$. By
\ref{item:ordinary-law:S3}, changing one variable at a hub $u$ changes
$\sigma_{\mathcal X}(zu)$ for at most $K_d$ vertices $z$. This changes $\widehat I_e$ by at
most $1/n$ for the at most $2K_d$ variables at $u$ that determine $\sigma_{\mathcal X}(xu)$
or $\sigma_{\mathcal X}(yu)$, and by at most $K_d/n^2$ for the others. So the sum of the
squared bounded-difference constants is $O_d(1/n)$, and
Theorem~\ref{thm:prelim:bounded-differences}, with $c_2$ playing the role of $t$, and a union
bound over the at most $n^2$ edges give $\widehat I_e(R_0,H_0)\ge c_2\ge\beta$ for all
$e\in E(P_{\rm el})$, except with probability $O(n^2)e^{-\Omega(n)}$. In particular, the
bound applies to every $e\in E(P_{\rm el})\setminus E(R_0)$.

\paragraph{Configurations for spoke transfer.}
Fix $v\in V$ and distinct $u,u'\in U$. Recall that
a configuration in $\mathcal T_P(v;u,u')$ consists of an $r$-cycle $C$ of $P_{\rm el}$ with a specified starting vertex and direction of traversal
and, for each $x\in V(C)$, a path $P_x$ on $r-1$ vertices,
listed from one end to the other, such that $vP_xv$ and $xP_xx$ are cycles of $P_{\rm el}$.
Its $r^2$ free vertices are distinct and avoid $v$, and together with $v$ they are
independent in $F_{\pi,\le3d}$.

We choose the first vertex of $C$ in $V$, each further vertex in the neighborhood of its
predecessor, and the last also in the neighborhood of the first. For each $x\in V(C)$ we choose the two ends
of $P_x$ in $N_P(v)\cap N_P(x)$, and then its internal vertices in order, each in the
neighborhood of its predecessor and the last also in the neighborhood of the second end.
For $r=3$ there are no internal vertices, and the second end is also chosen in the
neighborhood of the first. So each free vertex is chosen from the common neighborhood of
at most two vertices, or of three vertices when $r=3$. As
$\delta(P)\ge(\vartheta+\alpha)n$ with $\vartheta\ge1/2$, and $\vartheta\ge3/4$ when $r=3$
by Proposition~\ref{prop:four:lower}, such a common neighborhood has at least $2\alpha n$
vertices. Avoiding $v$, the vertices already chosen and their
neighbors in $F_{\pi,\le3d}$ removes at most $(r^2+1)(L+1)$ of them at each step, and then
all the chosen edges of $P$ lie in $P_{\rm el}$.
So each choice has at least $\alpha n$ options for large $n$, and
$|\mathcal T_P(v;u,u')|\ge(\alpha n)^{r^2}$.

For a configuration, the free vertices are $(3d,\pi)$-separated, so by
\ref{item:ordinary-law:S1} and \ref{item:ordinary-law:S2} their $2r^2$ spokes to $u$ and
$u'$ all lie in $H_0$ with probability $s^{2r^2}$. Its rim edges are
the $r$ edges of $C$ and, for each $x\in V(C)$, the $r-2$ edges of
$P_x$ and the four edges joining its ends to $v$ and $x$.
These $r^2+3r$ distinct edges all lie in $R_0$ with probability $q^{r^2+3r}$,
independently of the spokes. Hence, with the
two root spokes omitted as in
\eqref{eq:loads:ordinary-potential-transfers},
\begin{equation*}
 \mathbb E\widehat T_{v,u,u'}(R_0,H_0)
 \ge n^{-r^2}(\alpha n)^{r^2}p_*^{3r^2+3r}=2c_3.
\end{equation*}
The sum $\widehat T_{v,u,u'}(R_0,H_0)$ is a function of the indicators $\chi_f$ and of the
$6n$ spoke variables at $u$ and $u'$.
A rim edge incident with $v$ specifies one free vertex, and any other rim edge two. So
changing $\chi_f$ changes $\widehat T_{v,u,u'}$ by at most $2r^2/n$ for the at most $n$
edges $f$ at $v$, and by at most $4r^2/n^2$ for all other edges. Changing one spoke
variable changes $\sigma_{\mathcal X}(zu)$ or $\sigma_{\mathcal X}(zu')$ for at most $K_d$
vertices $z$, and so changes $\widehat T_{v,u,u'}$ by at most $K_dr^2/n$.
The sum of the squared bounded-difference constants is $O_{r,d}(1/n)$.
Theorem~\ref{thm:prelim:bounded-differences}, with $c_3$ playing the role of $t$, and a union
bound over the at most $n^3$ triples give $\widehat T_{v,u,u'}(R_0,H_0)\ge c_3\ge\beta$
simultaneously, except with probability $O(n^3)e^{-\Omega(n)}$, without
requiring $vu,vu'\in E(H_0)$.

Adding the failure probabilities for the spoke degrees, for $\widehat I_e$ and
$\widehat T_{v,u,u'}$, and for the estimates on
$\widehat L_e$, gives
\begin{equation*}
 \Pr(\mathcal E_{\rm ord,full}^c)=O(n^3)e^{-\Omega(n^{3/4})},
\end{equation*}
where the implicit constants depend only on $r,\vartheta,\alpha,\omega_*,p_*,\eta_*,d$.
For $n\ge n_0$ this is at most $n^{-20}$, which gives
\eqref{eq:prob:lem:reference:ordinary-numerical},
uniformly over the arrays $(a_u,b_u)_{u\in U}$ satisfying
\eqref{eq:completion:ordinary-pair-feasibility}.
\end{proof}

\Needspace{8\baselineskip}
\begin{lemma}
\label{lem:completion:ordinary-reference-cuts}
Let $0<\alpha<1/2$ and $\omega_*,p_*>0$, and set
$\delta_{\rm cut}:=\min\{\alpha/8,p_*/64\}$ and $h_{\rm cut}:=\alpha p_*/16$.
For every integer $d\ge2$, there is $n_0\in\mathbb N$, depending only
on $\alpha,\omega_*,p_*,d$, such that the following holds for $n\ge n_0$. Let $V,U$ be disjoint, with $|V|=n$ and
$\omega_*n\le|U|\le n$, and let $P$ be a graph on $V$ with
$\delta(P)\ge(1/2+\alpha)n$.
Let $\pi$ be a permutation of $V$ with $L_\pi>10d$, and let $(R_0,H_0)$
be an ordinary random completion subgraph on $(P,V,U,\pi)$ with parameters
$\varrho,s,d,(a_u),(b_u)$ as in Definition~\ref{def:ordinary-local-reference}.
Let $P_{\rm el}:=P-E(F_{\pi,\le3d})$ and
$q:=\varrho s$, and assume $q,s\ge p_*$.
Let $\vec P_{\rm el}$ be obtained by orienting each edge of $P_{\rm el}$
independently, with probability $1/2$ for either direction. These orientations are independent of the trials used to sample $R_0$ and of the arrays $(A_{u,a}),(G_{u,a}),(B_{u,x})$ defining $H_0$.
Let $\vec R_0$ be the orientation of $R_0$ inherited from
$\vec P_{\rm el}$, and let $R_0^\to$ be the bipartite
graph on $V_{\rm out},V_{\rm in}$ with $x_{\rm out}y_{\rm in}\in E(R_0^\to)$ if and only if
$x\to y\in E(\vec R_0)$.

Let $(A_1(H_0),A_2(H_0)):=(V,U)$ and
$(A_1(R_0^\to),A_2(R_0^\to)):=(V_{\rm out},V_{\rm in})$.
Let $\mathcal E_{\rm ord,cut}$ be the event that, for every
$J\in\{H_0,R_0^\to\}$ and $X\subseteq A_1(J)$, $Y\subseteq A_2(J)$,
writing $A_i:=A_i(J)$, one has
\begin{equation}
 e_J(X,Y)\ge 2h_{\rm cut}\min\{|A_2||X|,|A_1||Y|\}
 \quad\text{if }|X|/|A_1|+|Y|/|A_2|>1-2\delta_{\rm cut}.
 \label{eq:family:OF.C1}
\end{equation}
Then
\begin{equation}
  \Pr(\mathcal E_{\rm ord,cut}^c)\le n^{-20}.
 \label{eq:prob:lem:family:ordinary-cut-bounds}
\end{equation}
\end{lemma}
\begin{proof}
We apply Lemma~\ref{lem:cn:large-cuts-from-edge-counts} to $H_0$ and to $R_0^\to$. Its
degree conditions on $J$ follow from concentration of the degrees, and its condition on the edge
counts from McDiarmid's inequality (Theorem~\ref{thm:prelim:bounded-differences}) and a union bound over all pairs of sets.
Set $\alpha_{\rm cut}:=\alpha/2$,
$p_{\rm cut}:=p_*/2$, $\nu:=p_*/8$ and
$c_{\rm cut}:=p_{\rm cut}\alpha_{\rm cut}\nu^2/64$, so that
$\delta_{\rm cut}=\min\{\alpha_{\rm cut}/4,\nu/8\}$. We use
\ref{item:ordinary-law:S1}--\ref{item:ordinary-law:S3} and $K_d$ from
\ref{item:ordinary-law:S3}.

For $v\in V$, the indicators $\ind_{\{vu\in E(H_0)\}}$, $u\in U$, are independent with mean
$s\ge p_*$, so Chernoff's inequality (Lemma~\ref{lem:prelim:chernoff}) gives
$d_{H_0}(v)\ge p_*|U|/2\ge\nu|U|$ except with probability at most $\exp(-p_*\omega_*n/8)$.
For $u\in U$, the degree $d_{H_0}(u)$ has mean $sn$ and is a function of the $3n$
independent variables at $u$, each changing it by at most $K_d$. So McDiarmid's
bounded-differences inequality (Theorem~\ref{thm:prelim:bounded-differences}) gives
$d_{H_0}(u)\ge p_*n/2\ge\nu n$ except with probability at most $2\exp(-p_*^2n/(6K_d^2))$.
For each ordered pair $(x,y)$ with $xy\in E(P_{\rm el})$, the edge
$x_{\rm out}y_{\rm in}$ belongs to $R_0^\to$ with probability $q/2$.
Each edge $\{x,y\}$ of $P_{\rm el}$ is absent from $\vec R_0$ or oriented as $x\to y$ or
$y\to x$, and these outcomes are independent over the edges.
As $\Delta(F_{\pi,\le3d})\le6d$, we have $\delta(P_{\rm el})\ge(1/2+\alpha_{\rm cut})n$ for large $n$.
So the in- and outdegree of $\vec R_0$ at $x$ are sums of independent indicators with mean
at least $p_*n/4$, and Chernoff's inequality (Lemma~\ref{lem:prelim:chernoff}) gives that both are at least $p_*n/8=\nu n$,
except with probability at most $2\exp(-p_*n/32)$.
By a union bound over $v\in V$, $u\in U$ and $x\in V$, all these degree bounds hold except
with probability at most $5n\exp(-c_{\deg}n)$, where
$c_{\deg}:=\min\{p_*\omega_*/8,\,p_*^2/(6K_d^2),\,p_*/32\}$.

Let $S\subseteq V$ and $T\subseteq U$ with $|S|>\nu n/4$ and $|T|>\nu|U|/4$. Then
$\mathbb Ee_{H_0}(S,T)=s|S||T|$, and $e_{H_0}(S,T)$ is a function of at most $3n|U|$
independent variables, each changing it by at most $K_d$. As
$t:=(p_{\rm cut}\alpha_{\rm cut}/4)|S||T|\ge c_{\rm cut}n|U|$ and $|U|\ge\omega_*n$,
McDiarmid's inequality (Theorem~\ref{thm:prelim:bounded-differences}) gives
\begin{equation*}
 \Pr\bigl(e_{H_0}(S,T)<s|S||T|-t\bigr)
 \le2\exp\bigl(-2c_{\rm cut}^2\omega_*n^2/(3K_d^2)\bigr).
\end{equation*}
Let $G^\to$ be the bipartite graph with parts $V_{\rm out},V_{\rm in}$ in which
$x_{\rm out}y_{\rm in}$ is an edge precisely when $xy\in E(P_{\rm el})$, and let
$S\subseteq V_{\rm out}$ and $T\subseteq V_{\rm in}$ with $|S|,|T|>\nu n/4$. Then
$\mathbb Ee_{R_0^\to}(S,T)=(q/2)e_{G^\to}(S,T)$, and $e_{R_0^\to}(S,T)$ is a function of
the outcomes of the at most $n^2/2$ edges of $P_{\rm el}$, each changing it by at most
$1$. With $t:=(p_{\rm cut}\alpha_{\rm cut}/4)|S||T|\ge c_{\rm cut}n^2$, McDiarmid's inequality (Theorem~\ref{thm:prelim:bounded-differences}) gives
\begin{equation*}
 \Pr\bigl(e_{R_0^\to}(S,T)<(q/2)e_{G^\to}(S,T)-t\bigr)\le2\exp(-4c_{\rm cut}^2n^2).
\end{equation*}
There are at most $4^n$ pairs $(S,T)$ in each case. So for large $n$ all these lower
bounds on the edge counts hold, except with probability at most $e^{-n}$.

On these events we apply Lemma~\ref{lem:cn:large-cuts-from-edge-counts} with $\alpha_{\rm cut}$,
$p_{\rm cut}$, $\nu$ and $\delta_{\rm cut}$ playing the roles of its $\alpha$, $p_*$, $\nu$ and $\delta$.
For $H_0$ on the parts $(V,U)$, the graphs $K_{V,U}$ and $H_0$ and $s$ play the roles of
$G$, $J$ and $p$. For the rim cut, $G^\to$, $R_0^\to$ and $q/2$ play these roles, and the
minimum degree of $G^\to$ is $\delta(P_{\rm el})$. The lemma gives the large-cut condition
for $H_0$ and for $R_0^\to$, with
parameters $\delta_{\rm cut}$ and $\tfrac12\min\{\nu,p_{\rm cut}\alpha_{\rm cut}\}=p_*\alpha/8=2h_{\rm cut}$, as
$\alpha<1/2$. This proves
\eqref{eq:family:OF.C1}. By the preceding bounds, the failure probability is at most
$5n\exp(-c_{\deg}n)+e^{-n}$. For sufficiently large $n_0$ in terms of
$\alpha,\omega_*,p_*,d$, this is at most $n^{-20}$, which proves
\eqref{eq:prob:lem:family:ordinary-cut-bounds}.
\end{proof}

\Needspace{8\baselineskip}
\subsection{Marked sampling estimates}
\label{subsec:completion:marked-sampling}
Lemma~\ref{lem:completion:marked-reference} gives degree, neighborhood
and cut estimates for the marked random completion subgraph $\mathcal B$. For each marked
cycle $C\in\mathcal C^K_{c,3d}(P;V)$, Lemma~\ref{lem:completion:marked-reference-configurations}
bounds from below the number of hubs joined to every vertex of $C$
by a spoke of its prescribed type. For two distinct hubs it also bounds the number of cycles whose rim arcs are present and whose prescribed spokes are present at both hubs and, for two distinct rim roots, the number of tuples specifying the common path of the two rooted cycles.
For fixed $\pi$-invariant $A\subseteq V$ and $B\subseteq Y\subseteq U$,
Lemma~\ref{lem:completion:marked-reference-loads} estimates the
potential wheel loads $\widehat L_e$ in $\mathcal B[A\cup B]$ and the potential
vertex loads $\widehat Z^A_{v,u,j}$ for $v\in A$ and every $u\in Y$.
In all three lemmas the arrays $(a_u,b_u)_{u\in U}$ are fixed and satisfy
\eqref{eq:completion:pair-feasibility}.
Section~\ref{subsec:completion:marked-proofs} uses these lemmas in the proof of
Lemmas~\ref{lem:completion:marked-near:balance}--\ref{lem:completion:marked-near:packing}.

\begin{lemma}
\label{lem:completion:marked-reference}
Let $0<\gamma<1/2$, $0<\kappa,\varrho_*\le1$ and
$0<s_*\le1/100$, and let $c\ge8$ be an integer. Let
\begin{equation*}
 p_* :=\varrho_*s_*/2,\quad p_{K,*}:=p_* /(c-1),\quad t_*:=s_* /(c-1),
 \qquad
 \delta_D:=\frac{\min\{\gamma,p_{K,*},t_*\}}{256},\quad
 h_D:=\frac{\min\{\gamma p_{K,*},t_*\}}{128}.
\end{equation*}
Let $0<\varepsilon\le1$ and
$0<\delta_P\ll\varepsilon,\gamma,\kappa,\varrho_*,s_*,1/c$.
For every integer $d\ge2$ there is $N_0$ such that the following holds for $N\ge N_0$.
Let $|V|=N$, $\kappa N\le M:=|U|\le N$,
$\varrho\in[\varrho_*,1]$, $s\in[s_*,1/100]$ and $D_0:=2M/\varrho$.
Let $P$ be a graph on $V$ with
\begin{equation*}
 \delta(P)\ge(1/2+\gamma)N,\qquad
 d_P(v)=D_0\pm \delta_PN\quad(v\in V).
\end{equation*}
Let $\pi$ be a permutation of $V$ with $L_\pi>10d$, and fix arrays
$(a_u,b_u)_{u\in U}$ satisfying \eqref{eq:completion:pair-feasibility}.
Let $\mathcal B$ be the marked random completion subgraph of
Definition~\ref{def:completion:marked-sample} on $(P,V,U,\pi)$ with
parameters $c,\varrho,s,d,(a_u),(b_u)$.
Let $R^0,R^K$ be its rim digraphs and $H^0,H^K$ its spoke graphs, and let
$p:=\varrho s/2$ and $p_K:=p/(c-1)$.
For $j\in\{0,K\}$, let $D_{R^j}$ be the bipartite representation
\eqref{eq:digraph:bipartite-representation} of $R^j$, with parts $V_{\rm out},V_{\rm in}$.
With probability at least $1-N^{-20}$, the following hold simultaneously.
\begin{enumerate}[label=\textup{(\roman*)}]
\item
For $v\in V$ and distinct $x,y\in V$,
\begin{equation*}
 d_{R^0}^{\pm}(v)=pD_0\pm \varepsilon N,\qquad
 d_{R^K}^{\pm}(v)=p_KD_0\pm \varepsilon N,\qquad
 |N_{R^0}^+(x)\cap N_{R^0}^-(y)|\ge\tfrac32\gamma p^2N.
\end{equation*}
\item
The graph $D_{R^0}$ satisfies the
$(\min\{\gamma/64,p/128\},\gamma p/4)$ large-cut condition
\eqref{eq:cuts:large}. Each of $D_{R^0},D_{R^K}$ and the two spoke graphs
$H^0,H^K$ on $(V,U)$ satisfies the $(\delta_D,16h_D)$ large-cut condition.
\end{enumerate}
\end{lemma}
\begin{proof}
We apply Lemma~\ref{lem:pr:marked-realisation} to degree and neighborhood counts, and obtain
the large-cut conditions from Lemma~\ref{lem:cn:large-cuts-from-edge-counts}. Choose
$0<\xi\ll\varepsilon,\gamma,\kappa,\varrho_*,s_*,1/c$, and write $t:=s/(c-1)$ and
$(p_0,s_0,s_K):=(p,s,t)$, as in Lemma~\ref{lem:completion:marked-local-extensions}.

\paragraph{Degree and neighborhood counts.}
We apply Lemma~\ref{lem:pr:marked-realisation} once, with $2$ and $\xi$ playing the
roles of $h$ and $\varepsilon$, and with $V$ playing the role of every $A_i$ and $U$ playing the
role of every $B_i$. For $j\in\{0,K\}$, $u\in U$, $v\in V$ and distinct $x,y\in V$, the list
contains the spoke degrees $d_{H^j_{\mathcal B}}(u)$ and $d_{H^j_{\mathcal B}}(v)$, with hub
set $J_j=\{u\}$ in~\eqref{eq:cn:marked-row-count} and with $S_j=\{v\}$
in~\eqref{eq:cn:marked-index-count}, and the rim counts
\begin{equation*}
  d^\pm_{R^j_{\mathcal B}}(v),\qquad
 |N^+_{R^0_{\mathcal B}}(x)\cap N^-_{R^0_{\mathcal B}}(y)|,
\end{equation*}
with $S_j^+=\{v\}$ for the outdegree and $S_j^-=\{v\}$ for the indegree, and
$(S_0^+,S_0^-)=(\{x\},\{y\})$ for the last count.
In each pattern, the root sets and hub sets not listed are empty. The spoke degrees have
means $s_jN$ and $s_jM$. In the last pattern, the arcs $x\to z$ and $z\to y$ have distinct
physical edges, as $x\ne y$. So the rim counts have means $p_jd^\pm_{\overline R^j}(v)$ and
$p^2|N^+_{\overline R^0}(x)\cap N^-_{\overline R^0}(y)|$.
The list has at most $8N^2$ counts, of vertices in $V$ or of hubs in $U$, and $M\ge\kappa N$.
So, except with probability at most $16N^2\exp(-c_{2,d}\xi^2\kappa N)$, every count of
vertices is within $\xi N$ of its mean, and every count of hubs within $\xi M$.

The degrees $d^\pm_{\overline R^0}(v)$ and $d^+_{\overline R^K}(v)$ differ from $d_P(v)$, and
$d^-_{\overline R^K}(v)$ differs from $d_P(\pi(v))$, by at most $6d+1$, as at most $6d+1$
vertices $z$ have $\operatorname{dist}_\pi(v,z)\le3d$. Therefore the type-$0$ rim indegrees and
outdegrees have expectations $pD_0\pm p\delta_PN+O_d(1)$, and the type-$K$
expectations are $p_KD_0\pm p_K\delta_PN+O_d(1)$. As $\delta_P,\xi\le\varepsilon/4$, this gives the degree
estimates in~\textup{(i)} for sufficiently large $N$. These expectations are also at least
$p_j((1/2+\gamma)N-6d-1)$, so, as $\xi\le\gamma p_{K,*}/4\le\gamma p_j/4$, the type-$j$ in- and
outdegrees are at least $p_jN/2$ for large $N$.
For distinct $x,y$, the set $N^+_{\overline R^0}(x)\cap N^-_{\overline R^0}(y)$ consists of the
$z\in N_P(x)\cap N_P(y)$ at $\pi$-distance greater than $3d$ from $x$ and $y$, so it has at
least $2\gamma N-2(6d+1)$ elements. As $\xi\le\gamma p_{K,*}^2/4\le\gamma p^2/4$, this gives
$|N^+_{R^0_{\mathcal B}}(x)\cap N^-_{R^0_{\mathcal B}}(y)|\ge\tfrac32\gamma p^2N$ for large
$N$, which completes~\textup{(i)}.

\paragraph{Large-cut conditions.}
For $j\in\{0,K\}$, let $G_j$ be the bipartite representation of $\overline R^j$, with parts
$V_{\rm out},V_{\rm in}$ and an edge $x_{\rm out}y_{\rm in}$ for each arc $x\to y$ of
$\overline R^j$. Its minimum degree is at least
$\delta(P)-(6d+1)\ge(1/2+\gamma/2)N$ for large $N$.
The bipartite representation $D_{R^j_{\mathcal B}}$ of $R^j_{\mathcal B}$ is a subgraph of
$G_j$, and each edge of $G_j$ lies in $D_{R^j_{\mathcal B}}$ with probability $p_j$. So
$\mathbb Ee_{D_{R^j_{\mathcal B}}}(S,T)=p_je_{G_j}(S,T)$ for all $S\subseteq V_{\rm out}$
and $T\subseteq V_{\rm in}$. This count is a function of the independent states
$(C_e)_{e\in E(P)}$, and changing one state changes it by at most $1$, as an edge realizes
at most one arc. If $|S|,|T|>p_jN/8$, then
$(p_j\gamma/8)|S||T|\ge c_{\rm cut}N^2$, where $c_{\rm cut}:=p_{K,*}^3\gamma/512$, and
McDiarmid's bounded-differences inequality
(Theorem~\ref{thm:prelim:bounded-differences}) gives
\begin{equation*}
  \Pr\bigl(e_{D_{R^j_{\mathcal B}}}(S,T)<p_je_{G_j}(S,T)-(p_j\gamma/8)|S||T|\bigr)
 \le2\exp(-4c_{\rm cut}^2N^2).
\end{equation*}
Similarly, $\mathbb Ee_{H^j_{\mathcal B}}(S,T)=s_j|S||T|$ for $S\subseteq V$ and
$T\subseteq U$, and by Lemma~\ref{lem:interval:raw-law} this count is a function of at
most $3NM$ independent spoke variables, each changing it by at most $3d+1$. If
$|S|>s_jN/8$ and $|T|>s_jM/8$, then $(s_j/16)|S||T|\ge c'_{\rm cut}NM$, where
$c'_{\rm cut}:=t_*^3/1024$, and
\begin{equation*}
  \Pr\bigl(e_{H^j_{\mathcal B}}(S,T)<s_j|S||T|-(s_j/16)|S||T|\bigr)
 \le2\exp\bigl(-2(c'_{\rm cut})^2NM/(3(3d+1)^2)\bigr).
\end{equation*}
There are at most $4^N$ pairs $(S,T)$ in each case, and $M\ge\kappa N$. So for large $N$
all these lower bounds on the edge counts hold for both types, except with probability at
most $e^{-N}$.

Assume that these bounds hold and that the counts of the list are within their errors
of their means. We apply Lemma~\ref{lem:cn:large-cuts-from-edge-counts} for each $j\in\{0,K\}$.
For $D_{R^j_{\mathcal B}}$ we apply the lemma with
$G_j$, $\gamma/2$, $p_j$, $p_j$ and $p_j/2$ playing the roles of
its $G$, $\alpha$, $p$, $p_*$ and $\nu$. Its degree conditions hold by the minimum
degrees of $G_j$ and the bounds $d^\pm_{R^j_{\mathcal B}}(v)\ge p_jN/2$. So
$D_{R^j_{\mathcal B}}$ satisfies the large-cut condition with coefficient $\gamma p_j/4$
and with every $0<\delta\le\min\{\gamma/8,p_j/16\}$, in particular with $\delta_D$ and, for
$j=0$, with $\min\{\gamma/64,p/128\}$.
For $H^j_{\mathcal B}$ on the parts $(V,U)$ we apply the lemma with
$K_{V,U}$, $1/4$, $s_j$, $s_j$ and $s_j/2$ playing the roles of
its $G$, $\alpha$, $p$, $p_*$ and $\nu$. As $\xi\le t_*/2\le s_j/2$, the spoke degrees satisfy
$d_{H^j_{\mathcal B}}(u)\ge s_jN/2$ and $d_{H^j_{\mathcal B}}(v)\ge s_jM/2$. So
$H^j_{\mathcal B}$ satisfies the large-cut condition with coefficient $s_j/8$ and with
$\delta_D$, as $\delta_D\le t_*/16$.
Thus $D_{R^0_{\mathcal B}},D_{R^K_{\mathcal B}},
H^0_{\mathcal B},H^K_{\mathcal B}$ all have cut coefficient
at least $16h_D$, which proves~\textup{(ii)}.
Under these two assumptions (i) and (ii) hold. So they fail with probability at most
$16N^2\exp(-c_{2,d}\xi^2\kappa N)+e^{-N}$, which is at most $N^{-20}$ for $N\ge N_0$.
\end{proof}

For a typed extended graph $\mathcal Q=(R^0,R^K,H^0,H^K)$ as in
Definition~\ref{def:marked:common-paths} and a
marked directed cycle $C$ on $V$, recall from Section~\ref{gls:potential-compatible-hub-count} that $\widehat U_C(\mathcal Q)$
consists of the hubs $u$ satisfying $vu\in E(H^{t_C(v)})$ for every $v\in V(C)$,
where $t_C(v)=K$ at the marked head and $0$ elsewhere.
The rim arcs of $C$ are not required to belong to $\mathcal Q$. In contrast, $\mathcal C(u,u';\mathcal Q)$ consists
of marked cycles whose rim arcs and prescribed spokes at both hubs
belong to $\mathcal Q$.
The family $\mathcal F_j(v,v';u,u';\mathcal Q)$ consists of ordered
tuples $\mathbf z=(z_1,\ldots,z_{c-1})$ specifying the common path
$z_1\cdots z_{c-1}$ of $C_j(v,\mathbf z)$ and $C_j(v',\mathbf z)$.
These are the cycles $vz_1\cdots z_{c-1}v$ and
$v'z_1\cdots z_{c-1}v'$ with root type $j$ and the arc types prescribed in
Definition~\ref{def:marked:common-paths}.
All their prescribed rim arcs and the spokes of the prescribed types from each entry of $\mathbf z$ to both hubs
belong to $\mathcal Q$. Membership of the four root spokes
$vu,vu',v'u,v'u'$ in $H^j$ is not required.
The cycle and tuple families retain the separation and physical-edge
conditions of that definition, with no separation imposed between
$v$ and $v'$.

\begin{lemma}
\label{lem:completion:marked-reference-configurations}
Let $0<\alpha<1/2$, $0<\kappa,\varrho_*\le1$ and
$0<s_*\le1/100$, and let $c\ge8$ be an integer.
There is $\beta>0$ such that, for every integer $d\ge2$, there
is $N_0$ with the following property.
Let $|V|=N\ge N_0$, $\kappa N\le |U|\le N$,
and let $P$ be a graph on $V$ with $\delta(P)\ge(1/2+\alpha)N$.
Let $\mathcal B$ be the marked random completion subgraph of
Definition~\ref{def:completion:marked-sample}, with
$\varrho\in[\varrho_*,1]$, $s\in[s_*,1/100]$, permutation $\pi$
with $L_\pi>10d$, and fixed arrays $(a_u,b_u)_{u\in U}$
satisfying \eqref{eq:completion:pair-feasibility}.
The family $\mathcal C^K_{c,3d}(P;V)$ of~\eqref{eq:completion:parent-marked-cycles} consists of the directed $c$-cycles with one type-$K$ arc and $c-1$ type-$0$ arcs, a $(3d,\pi)$-separated vertex set in $V$, and $c$ distinct physical edges in $P$. The two-hub families are those of
Definition~\ref{def:marked:common-paths}, with separation $(3d,\pi)$.
With probability at least $1-N^{-20}$,
\begin{equation*}
 |\widehat U_C(\mathcal B)|\ge32\beta N
       \quad(C\in\mathcal C^K_{c,3d}(P;V)),\qquad
 |\mathcal C(u,u';\mathcal B)|\ge16\beta N^c
       \quad(u\ne u'\in U),
\end{equation*}
\begin{equation*}
 |\mathcal F_j(v,v';u,u';\mathcal B)|\ge16\beta N^{c-1}
 \quad(v\ne v'\in V,\ u\ne u'\in U,\ j\in\{0,K\})
\end{equation*}
hold simultaneously.
\end{lemma}
\begin{proof}
For the hub counts $|\widehat U_C|$ we use Lemma~\ref{lem:pr:marked-realisation}. For the
two-hub families we count the cycles of $\mathcal C^K_{c,3d}(P;V)$ and the tuples $\mathbf z$ described below,
bound the probability that each of them has its required rim arcs and spokes in $\mathcal B$, and apply McDiarmid's inequality (Theorem~\ref{thm:prelim:bounded-differences}) over the
physical-edge states and the spoke variables at the two hubs.
Set $p_{K,*}:=\varrho_*s_*/(2(c-1))$, $t_*:=s_*/(c-1)$, $a_{\rm cnt}:=\alpha t_*^2$,
$\beta:=\min\{\kappa t_*s_*^{c-1},p_{K,*}^{2c}a_{\rm cnt}^c\}/64$ and $\xi:=\beta$.
Write $M:=|U|$, $p:=\varrho s/2$, $p_K:=p/(c-1)$ and $t:=s/(c-1)$, so that $p,p_K\ge p_{K,*}$ and
$s,t\ge t_*$.
\paragraph{Hub counts.}
For $C\in\mathcal C^K_{c,3d}(P;V)$ with marked head $y_C$, we have
$\widehat U_C(\mathcal B)=N_U^{\rm mark}(U;V(C)\setminus\{y_C\},\{y_C\})$ in
\eqref{eq:cn:marked-index-count}, and $V(C)$ is $(3d,\pi)$-separated.
We apply Lemma~\ref{lem:pr:marked-realisation} to these counts, with $c$ and $\xi$ playing the
roles of $h$ and $\varepsilon$. It gives
$|\widehat U_C(\mathcal B)|\ge M(ts^{c-1}-\xi)\ge\kappa N(t_*s_*^{c-1}-\beta)\ge32\beta N$
simultaneously for all $C\in\mathcal C^K_{c,3d}(P;V)$, as $\beta\le\kappa t_*s_*^{c-1}/64$, except with
probability at most $2N^c\exp(-c_{c,d}\beta^2\kappa N)$, where $c_{c,d}$ is the constant
$c_{h,d}$ of that lemma for $h=c$.

\paragraph{Cycles and tuples.}
Each $C\in\mathcal C^K_{c,3d}(P;V)$ is indexed by its tuple $(x_0,\ldots,x_{c-1})$, obtained by
following the arcs from the marked head. Its type-$0$ arcs are $x_{i-1}\to x_i$ and its
type-$K$ arc is $x_{c-1}\to x_0$, so the entries are at mutual $\pi$-distance greater than
$3d$, $x_{i-1}x_i\in E(P)$ for $1\le i\le c-1$ and $x_{c-1}\pi(x_0)\in E(P)$.
Conversely, every tuple with these properties indexes a cycle of $\mathcal C^K_{c,3d}(P;V)$, since
its $c$ physical edges are distinct, as we show below.
We choose $x_0\in V$, then
$x_i\in N_P(x_{i-1})$ for $1\le i\le c-2$,
and finally $x_{c-1}\in N_P(x_{c-2})\cap N_P(\pi(x_0))$.
For distinct $v,v'\in V$ and $j\in\{0,K\}$, we also count the tuples
$\mathbf z=(z_1,\ldots,z_{c-1})$ of vertices at mutual $\pi$-distance greater than $3d$ and
at $\pi$-distance greater than $3d$ from $v$ and $v'$, such that every arc of
$C_j(v,\mathbf z)$ and $C_j(v',\mathbf z)$ has its physical edge in $P$.
For $j=K$, we choose
$z_1\in N_P(v)\cap N_P(v')$ and
$z_{c-1}\in N_P(\pi(v))\cap N_P(\pi(v'))$, then
$z_i\in N_P(z_{i-1})$ for $2\le i\le c-3$,
and finally $z_{c-2}\in N_P(z_{c-3})\cap N_P(z_{c-1})$.
For $j=0$, both $z_1$ and $z_{c-1}$
lie in $N_P(v)\cap N_P(v')$.
The next entries satisfy $z_2\in N_P(z_1)$ and
$z_3\in\pi^{-1}(N_P(z_2))$, as the marked arc $z_2\to z_3$ requires the edge
$\{z_2,\pi(z_3)\}$ of $P$.
For $4\le i\le c-3$, we choose $z_i\in N_P(z_{i-1})$,
followed by $z_{c-2}\in N_P(z_{c-3})\cap N_P(z_{c-1})$.
Since $c\ge8$, the indices $2$ and $3$ are distinct from the endpoint
indices $1,c-1$ and from the index $c-2$ of the last entry chosen.
We call the entries $x_i$ and $z_i$ of these tuples free vertices. No separation is imposed between
the roots $v$ and $v'$.

Each free vertex is chosen from $V$, from the neighborhood of one vertex or the preimage
of such a neighborhood under $\pi$, or from the common neighborhood of two vertices, hence from a set of at least
$2\alpha N$ vertices, as $\delta(P)\ge(1/2+\alpha)N$. The distance conditions
exclude at most $(c+2)(6d+1)$ vertices at any choice.
So for sufficiently large $N$ each choice has at least $\alpha N$ possibilities, and there
are at least $(\alpha N)^c$ cycles in $\mathcal C^K_{c,3d}(P;V)$ and, for all distinct $v,v'$ and each $j$, at
least $(\alpha N)^{c-1}$ such tuples $\mathbf z$.

For a tuple $(x_0,\ldots,x_{c-1})$, the vertex $\pi(x_0)$ is not an entry, by the separation
and $L_\pi>10d$. So $x_0x_1\cdots x_{c-1}\pi(x_0)$ is a path, and its $c$ edges, the physical
rim edges of the cycle, are distinct. For the rooted cycles, every free vertex and its
successor avoid the other free vertices and the roots. When $j=K$, the two closing edges of $P$ are
$\{z_{c-1},\pi(v)\}$ and $\{z_{c-1},\pi(v')\}$. The vertices $\pi(v),\pi(v')$ may coincide with the opposite roots,
but neither can be a free vertex. The first and last free vertices are
distinct, so no closing edge coincides with an opening edge. When
$j=0$, the two cycles share the edge $\{z_2,\pi(z_3)\}$ for their marked arc,
and $\pi(z_3)$ is distinct from all rim vertices of both cycles, by the separation and
$L_\pi>10d$.
The two rooted cycles prescribe the same direction and type on every arc of their common auxiliary path, and hence the same state on the physical edge of each such arc. The four remaining arcs have distinct physical edges outside this path's physical edge set. Thus each such tuple $\mathbf z$ satisfies the physical-edge conditions of Definition~\ref{def:marked:common-paths} under the stated separation assumptions and $L_\pi>10d$.

\paragraph{Expectations.}
Fix distinct $u,u'\in U$. By Definition~\ref{def:completion:marked-sample} and
Lemma~\ref{lem:interval:raw-law}, a spoke $xw$ has type $K$
with probability $t$ and type $0$ with probability $s$, for a fixed hub $w$ the values
$\sigma_{\mathcal X}(xw)$ are jointly independent as $x$ ranges over a $(3d,\pi)$-separated
set, and the values at distinct hubs are independent. The states $(C_e)_{e\in E(P)}$ are
independent of each other and of the spoke variables.
A cycle of $\mathcal C^K_{c,3d}(P;V)$ with tuple $(x_0,\ldots,x_{c-1})$ belongs to $\mathcal C(u,u')$ if $x_0$ has
type-$K$ spokes and $x_1,\ldots,x_{c-1}$ have type-$0$ spokes at both $u$ and $u'$, and its
$c$ distinct physical rim edges receive their prescribed states. The $2c$ spokes are all
present with probability $(ts^{c-1})^2\ge t_*^{2c}$. The auxiliary endpoints of each
required arc are at $\pi$-distance greater than $3d$, so its physical edge realizes the arc
with probability $p$ for type $0$ and $p_K$ for type $K$, both at least $p_{K,*}$. Hence
\begin{equation*}
 \mathbb E|\mathcal C(u,u')|\ge(\alpha N)^ct_*^{2c}p_{K,*}^c
 \ge p_{K,*}^{2c}a_{\rm cnt}^cN^c\ge64\beta N^c.
\end{equation*}
For distinct roots $v,v'\in V$ and $j\in\{0,K\}$, such a tuple $\mathbf z$ belongs to
$\mathcal F_j(v,v';u,u')$ if every $z_i$ has its prescribed spokes at $u$ and $u'$, and the
physical rim edges of $C_j(v,\mathbf z)$ and $C_j(v',\mathbf z)$ receive their
prescribed states. These are states of at most $2c$ distinct edges, and they are consistent,
as shown above. The four root spokes $vu,vu',v'u,v'u'$ are not required. As the entries of
$\mathbf z$ are $(3d,\pi)$-separated, the required spokes are all present with probability at
least $t_*^{2(c-1)}$, and the states have probability at least $p_{K,*}^{2c}$. So
\begin{equation*}
 \mathbb E|\mathcal F_j(v,v';u,u')|\ge(\alpha N)^{c-1}t_*^{2(c-1)}p_{K,*}^{2c}
 \ge p_{K,*}^{2c}a_{\rm cnt}^cN^{c-1}\ge64\beta N^{c-1}.
\end{equation*}

\paragraph{Concentration.}
Both counts are functions of the independent states $(C_e)_{e\in E(P)}$ and of the $6N$
independent variables $A_{w,a},G_{w,a},B_{w,x}$ with $w\in\{u,u'\}$ and $a,x\in V$.
By Lemma~\ref{lem:interval:raw-law}, changing one of these spoke variables changes
$\sigma_{\mathcal X}(xw)$ for at most $3d+1$ vertices $x$.
For $|\mathcal C(u,u')|$, changing one state $C_e$ affects
at most $4cN^{c-2}$ cycles of $\mathcal C^K_{c,3d}(P;V)$, since the arc of such a cycle with physical edge $e$ is one of the at most four auxiliary arcs realized by the states of $e$, and this arc and its index in the tuple fix two entries.
Changing one spoke variable affects at most $c(3d+1)N^{c-1}$ cycles of $\mathcal C^K_{c,3d}(P;V)$.
The sum of the squared bounded-difference constants is therefore at most
$8c^2N^{2c-2}+6c^2(3d+1)^2N^{2c-1}\le12c^2(3d+1)^2N^{2c-1}$.
For $|\mathcal F_j(v,v';u,u')|$, at most $4N$ edges $e$ of $P$
meet $\{v,v',\pi(v),\pi(v')\}$. Changing the state of such an edge affects at most
$8cN^{c-2}$ such tuples, as its arc in one of the two rooted cycles fixes an entry.
Any other edge that such a tuple $\mathbf z$ uses is the physical edge of arcs of the
common auxiliary path $z_1\cdots z_{c-1}$ only, so changing its state affects at most
$4cN^{c-3}$ such tuples. Changing one spoke variable affects at most $c(3d+1)N^{c-2}$
such tuples. The sum of the squared bounded-difference constants
is at most
$256c^2N^{2c-3}+8c^2N^{2c-4}+6c^2(3d+1)^2N^{2c-3}\le12c^2(3d+1)^2N^{2c-3}$, as $3d+1\ge7$.

The lower bounds $16\beta N^c$ and $16\beta N^{c-1}$
are at most a quarter of these expectations. So McDiarmid's bounded-differences
inequality (Theorem~\ref{thm:prelim:bounded-differences}), with $48\beta N^c$ and
$48\beta N^{c-1}$ playing the role of $t$, shows that each of these lower bounds fails with
probability at most $2\exp(-\beta^2N/(c(3d+1))^2)$.
There are at most $N^2$ ordered hub pairs and
$2N^4$ choices of $(j,v,v',u,u')$. Together with the failure probability of the hub counts,
the three conclusions fail with probability at most $N^{-20}$ for $N\ge N_0$.
\end{proof}

The next lemma estimates the potential vertex loads $\widehat Z^A_{v,u,j}$ and the potential wheel loads $\widehat L_e$.
In \eqref{eq:loads:marked-local-potential}, the contribution of a
cycle $C\in\mathcal C^K_{c,3d}(P;A)$ containing $v$ with $t_C(v)=j$ to
$\widehat Z^A_{v,u,j}$ is $\omega_{A,u}(C)$ times the product
of the membership indicators of all rim arcs and spokes in
$W(C,u)$ except $(v,u,j)$.
In \eqref{eq:loads:marked-potential-seed}, the contribution of a
wheel of $\mathcal W_0$ containing the typed rim arc or spoke $e$ to
$\widehat L_e$ is its weight under $w_0$ times the product of
the indicators of all its arcs and spokes except $e$.
Thus both sums are defined even when their root is absent.
In the next lemma, $\widehat Z^A_{v,u,j}$ is evaluated for every
$u\in Y$, whereas $\widehat L_e$ uses the restriction to $A\cup B$.

\begin{lemma}
\label{lem:completion:marked-reference-loads}
Let $c\ge8$ be an integer, and let $0<\varrho_*\le1$,
$0<s_*\le1/100$, $K_{\rm out}>0$ and $B_{\lambda}>1$.
There is $B_{\omega}>1$ such that, for every $\tau,\eta>0$ and
integer $d\ge2$, there is $a_0$ with the following property.
Let $\mathcal B$ be the marked random completion subgraph of
Definition~\ref{def:completion:marked-sample} on $(P,V,U,\pi)$, with
$\varrho\in[\varrho_*,1]$, $s\in[s_*,1/100]$, $L_\pi>10d$
and fixed arrays $(a_u,b_u)_{u\in U}$ satisfying
\eqref{eq:completion:pair-feasibility}. Let
$p:=\varrho s/2$, $p_K:=p/(c-1)$ and $t:=s/(c-1)$.
Let $A\subseteq V$ and $B\subseteq Y\subseteq U$ be fixed before sampling, with
\begin{equation*}
 \pi(A)=A,\quad a:=|A|\ge a_0,\quad
  b:=|B|,\quad |Y|\le K_{\rm out}a,\quad
 a/2\le D_A:=2b/\varrho\le2a.
\end{equation*}
Each $C\in\mathcal C^K_{c,3d}(P;A)$ is indexed by its tuple
$(x_0,\ldots,x_{c-1})$, obtained by following the arcs from the marked head.
Let $\lambda_A:\mathcal C^K_{c,3d}(P;A)\to\mathbb R_{\ge0}$ be fixed before sampling.
For every ordered pair $(x,y)$ with $xy\in E(P[A])$, assume that
\begin{equation*}
\begin{aligned}
 \sum_{\substack{C\in\mathcal C^K_{c,3d}(P;A)\\x_i=x,\ x_{i+1}=y}}\lambda_A(C)
 &=1\pm\tau
 &&\bigl(0\le i<c-1,\ \operatorname{dist}_\pi(x,y)>3d\bigr),\\
 \sum_{\substack{C\in\mathcal C^K_{c,3d}(P;A)\\x_{c-1}=x,\ \pi(x_0)=y}}\lambda_A(C)
 &=1\pm\tau
 &&\bigl(\operatorname{dist}_\pi(x,\pi^{-1}(y))>3d\bigr).
\end{aligned}
\end{equation*}
Assume also that
\begin{equation*}
 \sum_{\substack{C\in\mathcal C^K_{c,3d}(P;A)\\x_i=v}}\lambda_A(C)=(1\pm\tau)D_A
 \quad(0\le i<c,\ v\in A),\qquad
 B_{\lambda}^{-1}a^{2-c}\le\lambda_A(C)\le B_{\lambda}a^{2-c}
 \quad(C\in\mathcal C^K_{c,3d}(P;A)).
\end{equation*}
For $u\in Y$ we define
\begin{equation}
 \omega_{A,u}(C):=\frac{\lambda_A(C)}{D_Ap^{c-1}p_Ks^{c-1}},
 \qquad w_0(W(C,u)):=\omega_{A,u}(C)\quad(u\in B).
 \label{eq:family:marked-seed}
\end{equation}
For every $C\in\mathcal C^K_{c,3d}(P;A)$ and $u\in Y$, the value $\omega_{A,u}(C)$
lies between $B_{\omega}^{-1}a^{1-c}$ and $B_{\omega}a^{1-c}$.
For $u\in B$, the same bounds hold for $w_0(W(C,u))$.
With probability at least $1-a^{-20}$, we have simultaneously
\begin{equation*}
 \widehat Z^A_{v,u,j}(\mathcal B;\omega_{A,u})=1\pm(\tau+\eta)
       \quad(v\in A,\ u\in Y,\ j\in\{0,K\}),
\end{equation*}
\begin{equation*}
 \widehat L_e(\mathcal B[A\cup B];w_0)=1\pm (\tau+\eta)
       \quad(e\in\mathfrak E^{\rm mark}(A,B)).
\end{equation*}
Here the potential roots in $\mathfrak E^{\rm mark}(A,B)$
(Definition~\ref{def:completion:marked-host}) are the
arcs $(x,y,j)$ on $A$ with $\operatorname{dist}_\pi(x,y)>3d$ and
$\operatorname{phys}(x,y,j)\in E(P)$, together with all typed spokes
in $A\times B\times\{0,K\}$, whether or not they occur in $\mathcal B$.
\end{lemma}
\begin{proof}
We compute the expectations of the potential loads and then apply
Lemma~\ref{lem:pr:wi-interactions} and McDiarmid's inequality (Theorem~\ref{thm:prelim:bounded-differences}).
Set $p_*:=\varrho_*s_*/2$, $p_{K,*}:=p_* /(c-1)$, and take
$B_{\omega}:=2B_{\lambda}/(p_*^{c-1}p_{K,*}s_*^{c-1})$. The coefficient bounds follow from
$a/2\le D_A\le2a$.
All coefficient functions are fixed throughout the experiment.
Each potential load omits its root indicator. For a fixed hub $u$ and rim
position, the expected contribution of a cycle $C\in\mathcal C^K_{c,3d}(P;A)$ is its weight
$\omega_{A,u}(C)$ times the probability that all the other required arcs
and spokes occur. The rim states belong to distinct physical edges and are independent
of one another and of the spoke assignments. Since $V(C)$ is $(3d,\pi)$-separated,
Lemma~\ref{lem:interval:raw-law} gives joint independence of the spoke
assignments at $u$ on $V(C)$. Substituting \eqref{eq:family:marked-seed} and, for a
rim root, summing over the $b$ hubs in $B$ gives the factors below.
Each factor multiplies the sum of $\lambda_A(C)$ over cycles with the
prescribed arc at that position or, for a spoke at $v$, with $x_i=v$.
For a closing arc with ordered physical endpoints $(x,y)$, this means
$x_{c-1}=x$ and $\pi(x_0)=y$.
\begin{equation*}
\begin{array}{c|c}
 \text{root and position}&\text{factor}\\\hline
 \text{marked rim arc}&bt/(D_Ap_K)=1\\
 \text{unmarked rim arc, one unmarked position}&bt/(D_Ap)=1/(c-1)\\
 \text{marked spoke, at the head of the type-$K$ arc}&1/D_A\\
 \text{unmarked spoke, one unmarked position}&t/(D_As)=1/((c-1)D_A).
\end{array}
\end{equation*}
For a potential arc or spoke of type $0$, we sum over its $c-1$ permitted positions. The positional assumptions imply
$\mathbb E\widehat L_e=1\pm\tau$.
In~\eqref{eq:loads:marked-local-potential}, $\widehat Z^A_{v,u,j}$ fixes the hub $u$ and omits the indicator of the type-$j$ spoke $vu$. Its mean has the same
formula for every $u\in Y$, including $u\notin B$. The denominator
remains $D_A=2|B|/\varrho$.
These expectations are over the random completion subgraph $\mathcal B$, without conditioning
on the presence of the root arc or spoke.

For a fixed root, Lemma~\ref{lem:pr:wi-interactions} requires the sum
of the coefficients of the products containing the indicator of each
typed arc or spoke. This sum is zero for the root itself. Once the
root position is specified, a spoke root leaves $c-1$ rim vertices
free, and a rim root leaves $c-2$ rim vertices and the hub in $B$ free.

We count the other edges according to whether they share an auxiliary endpoint with the root.
Within a wheel, any two distinct edges share at most one auxiliary
endpoint. Among the edges appearing in the products, $O(a)$
share an endpoint with the root. Once the two positions are specified,
such an edge fixes one more rim vertex or the hub. The remaining
$O(a^2)$ edges each fix two more choices. There are only a
bounded number of positions, and each free choice has at most $a$
possibilities since $|B|=\varrho D_A/2\le a$. Consequently the number of products
containing a given indicator is $O(a^{c-2})$ in the first group and
$O(a^{c-3})$ in the second. Each coefficient is at most $B_{\omega}a^{1-c}$, giving
the required coefficient sums $O(a^{-1})$ and $O(a^{-2})$ with
constants depending only on $c,B_{\omega}$.
For each physical rim edge $e$, the state $C_e$ determines
which typed rim arc, if any, is present.
By Lemma~\ref{lem:interval:raw-law}, the indicator $\ind_{\{vu\in E(H^j_{\mathcal B})\}}$
is determined by the activation variables at $(u,\pi^i(v))$ for $-2d\le i\le d$, the
start-color variables at $(u,\pi^i(v))$ for $-d\le i\le0$ and the label-color variable
at $(u,v)$.
There are at most $4d+3$ such variables. Changing a variable at $(u,z)$
can change $\sigma_{\mathcal X}(xu)$ only for
$x\in\{\pi^{-d}(z),\ldots,\pi^{2d}(z)\}$, all at the same hub $u$.
Hence at most $2(3d+1)$ indicators $\ind_{\{xu\in E(H_{\mathcal B}^j)\}}$, $j\in\{0,K\}$, can change.
Lemma~\ref{lem:pr:wi-interactions}, with $8d+6$ playing the role of $B$,
gives a sum of squared bounded-difference constants at most $C_{\rm sq}/a$ for each
load, where $C_{\rm sq}$ depends only on $c,B_\omega,d$.
By McDiarmid's bounded-differences inequality
(Theorem~\ref{thm:prelim:bounded-differences}), with $\eta$ playing the role of $t$, each
load differs from its expectation by at least $\eta$ with probability at most
$2\exp(-2\eta^2a/C_{\rm sq})$. As $|Y|\le K_{\rm out}a$, the number of roots is polynomial
in $a$, so a union bound gives failure probability at most $a^{-20}$ for $a\ge a_0$.
\end{proof}

\section{Proofs of the cover-down and terminal absorber lemmas}
\label{sec:completion:proof}
Section~\ref{subsec:completion:ordinary-proofs} proves
Lemmas~\ref{lem:completion:ordinary-near:balance}--\ref{lem:completion:ordinary-near:packing} on the
completion hosts close to the ordinary random completion subgraph, and then
Lemmas~\ref{lem:completion:ordinary-vortex} and~\ref{lem:completion:ordinary-absorbers}.
Section~\ref{subsec:completion:marked-proofs} does the same for marked wheels. In each
case we fix the coefficient functions of the local and packing estimates before sampling
$\mathcal B$, prove that with high probability the estimates hold for $\mathcal B$ in a stronger
form, by the results of Section~\ref{subsec:completion:reference-estimates} and further
concentration bounds, and carry them to every completion host close to $\mathcal B$.
Each cover-down lemma follows by applying the corresponding
cover-down step (Lemma~\ref{lem:completion:ordinary-cover-down} or~\ref{lem:completion:marked-cover-down}) at every level of the vortex except the last, starting from the given
completion host. Each
remainder differs little from $\mathcal B$ on its level and, if another step follows,
agrees with $\mathcal B$ on the next level. When $\mathcal B$
satisfies the hypotheses on $(R,H)$ in Theorem~\ref{thm:new:ordinary-relative-absorber}
or on $\mathcal Q$ in Theorem~\ref{thm:new:marked-relative-absorber}, we choose $\mathcal A$, the union of
absorbers in $\mathcal B$, one for
each extended subgraph $L\subseteq\mathcal B[V_\ell\cup U_\ell]$ that is
$r$-wheel-divisible in the ordinary case and marked $c$-wheel-divisible in the marked
case, such that $\mathcal A\cup L$ has the required wheel decomposition for every such
$L$.

Both subsections restrict the random completion subgraph to subsets. Let $\mathcal B$ be the
ordinary or the marked random completion subgraph on $(P,V,U,\pi)$, and fix $A\subseteq V$ with
$\pi(A)=A$ and $B\subseteq U$. By Section~\ref{subsec:completion:restrictions}, the spoke
assignments on $A\times B$ are determined by the activation, start-color and label-color
variables at the pairs $(u,z)\in B\times A$. As $\pi(A)=A$, every cycle of $\pi|_A$ is a
cycle of $\pi$, and in the marked case a typed rim arc of $\mathcal B$ has both auxiliary
endpoints in $A$ if and only if its physical image is an edge of $P[A]$. So $\mathcal B[A\cup B]$ is the random completion subgraph of
the same kind on $(P[A],A,B,\pi|_A)$, with the same parameters and the arrays
$(a_u)$, $(b_u)$ restricted to $u\in B$.

\subsection{Ordinary completion}
\label{subsec:completion:ordinary-proofs}
This subsection proves
Lemmas~\ref{lem:completion:ordinary-near:balance}--\ref{lem:completion:ordinary-near:packing},
which completes the proof of the cover-down step, and then
Lemmas~\ref{lem:completion:ordinary-vortex} and~\ref{lem:completion:ordinary-absorbers}.

\paragraph{Constants.}
Let $r$, $\alpha_0<1/2$, $\varrho_*$ and $s_*$ be as in Setting~\ref{set:completion:ordinary-step}.
By Proposition~\ref{prop:four:lower}, $\delta_{C_r}\ge1/2$ and $\delta_{C_3}\ge3/4$.
Recall that $\alpha=\alpha_0/40$, and set $\kappa:=\varrho_*/8$ and $q_*:=\varrho_*s_*$.
Fix $B_\lambda$, depending only on $r$ and $\alpha$, such that
Theorem~\ref{thm:four:dense-spread} holds with $r$ playing the role of $\ell$ and with
$B_\lambda/2$ as its constant (its bounds remain true when the constant is increased).
In \eqref{eq:family:OF.A11}, $B_\lambda$ plays the role of $B_P$.
Let $k$, $\beta_{\rm pack}$ and $B_\omega$ be the constants $k$, $\beta$ and $B_\omega$ given by
Lemma~\ref{lem:completion:ordinary-reference} when $\delta_{C_r}$, $\kappa$ and $q_*$
play the roles of $\vartheta$, $\omega_*$ and $p_*$.
Let $\delta_{\rm cut}$ and $h_{\rm cut}$ be the constants given by
Lemma~\ref{lem:completion:ordinary-reference-cuts} when $\kappa$ and $q_*$ play the
roles of $\omega_*$ and $p_*$.
Let $\beta_{\rm ext}$ and $\varepsilon_{\rm ext}$ be the constants $\beta_*$ and
$\varepsilon_0$ of Lemma~\ref{lem:completion:local-extensions}.
Let $B_{\rm fac}$, $a_{\rm fac}$, $C_{\rm fac}$ and $\varepsilon_{\rm fac}$ be the
constants $B_\omega$, $a_*$, $C_{\rm err}$ and $\varepsilon_0$ of
Lemma~\ref{lem:completion:ordinary-local-factor} with $q_*$ playing the role of $p_*$.
Set $\beta_{\rm abs}:=\min\{\kappa\beta_{\rm ext},s_*^2/2\}$, and let $\eta_{\rm abs}$
and $\epsilon_{\rm abs}$ be the constants $\eta$ and $\epsilon_{\rm abs}$ given by
Theorem~\ref{thm:new:ordinary-relative-absorber} when $\beta_{\rm abs}$, $a_{\rm fac}$ and
$B_{\rm fac}$ play the roles of $\beta$, $a_*$ and $B_\omega$. Set
\begin{equation*}
 \omega_{\rm est}:=\min\{\kappa,1/B_\lambda,1/B_\omega,\beta_{\rm pack}/8,
 \delta_{\rm cut},h_{\rm cut}/4\},\qquad
 C_{\rm ch}:=C_{\rm ch}^{\rm ord}(r,k,\kappa,q_*,B_\lambda,B_\omega),\qquad
 C_{\rm inc}:=2C_{\rm ch},
\end{equation*}
with $C_{\rm ch}^{\rm ord}$ from \eqref{eq:completion:ordinary-change-constant}.
All these constants depend only on $r,\alpha_0,\varrho_*$ and $s_*$.
By Lemma~\ref{lem:completion:ordinary-reference}, $k\ge\max\{r+2,m_0(r,\alpha/4)\}$, and
$\omega_{\rm est}\le\kappa=\varrho_*/8$. These are the two properties stated in
Section~\ref{subsec:completion:ordinary-plan}.

\begin{proof}[Proof of Lemmas~\ref{lem:completion:ordinary-near:balance}--\ref{lem:completion:ordinary-near:packing}]
We work in Setting~\ref{set:completion:ordinary-step}. We may assume that the constants of
\eqref{eq:completion:ordinary-near-hierarchy} satisfy, with a new constant
$\delta_{\rm sam}$,
\begin{equation}
 0<\delta\ll\delta_{\rm sam}
 \ll\delta_{\rm bal}\ll\sigma\ll\eta_{\rm bal}\ll\gamma
 \ll\epsilon\ll\varepsilon_*
 \ll1/C_{\rm inc},\omega_{\rm est},1/k,\alpha_0,\varrho_*,s_*,1/r,
 \label{eq:completion:ordinary-proof-hierarchy}
\end{equation}
and we set $\delta_P:=32\delta$. As $1/N\ll1/d,\delta$, we
may also assume that $6d\le\delta_{\rm sam}m/128$ and that every integer at least
$\kappa\epsilon N/8$ is at least $2/(9\alpha)$ and exceeds the thresholds of
Theorem~\ref{thm:four:dense-spread} and
Lemmas~\ref{lem:completion:ordinary-reference}
and~\ref{lem:completion:ordinary-reference-cuts} for the parameters used below.

\paragraph{The domains.}
The estimates concern the two local tuples of
\eqref{eq:completion:ordinary-local-domains} and the packing pair $(V',U')$. Let
$(A,B)$ be one of $(V,U)$, $(V',U')$ and $(I',J')$, and set $a:=|A|$ and
$D_A:=2|B|/\varrho$. Then every $v\in V$ satisfies
\begin{equation}
 d_P(v;A)=D_A\pm\delta_Pa/8,\qquad
 d_P(v;A)>(\delta_{C_r}+10\alpha)a,\qquad
 \frac a2\le D_A\le2a,\qquad \kappa a\le|B|\le a,
 \label{eq:completion:ordinary-domain-bounds}
\end{equation}
and $N\le3a/\epsilon$. For $(V,U)$ the first two bounds are in
\eqref{eq:family:protected-profiles:ordinary}. For the other two pairs,
\eqref{eq:protected:geometry:ordinary} gives $|V'|\ge N-2\epsilon m\ge N/2$ and
$|I'|\ge(1-2\epsilon)m\ge m/2$, and, as $T\subseteq I\subseteq V$,
\eqref{eq:family:protected-profiles:ordinary} gives
\begin{equation*}
 d_P(v;V')=d_P(v)-d_P(v;T)=2|U'|/\varrho\pm2\delta N,\qquad
 d_P(v;I')=d_P(v;I)-d_P(v;T)=2|J'|/\varrho\pm2\delta m.
\end{equation*}
So the error is at most $4\delta a=\delta_Pa/8$ in both cases. Also,
$d_P(v;V')\ge d_P(v)-|T|\ge(\delta_{C_r}+\alpha_0/2-2\epsilon)N$ and
$d_P(v;I')\ge d_P(v;I)-|T|\ge(\delta_{C_r}+\alpha_0/2-2\epsilon)m$, which exceed
$(\delta_{C_r}+10\alpha)a$ as $10\alpha=\alpha_0/4$. In all three cases, the first two
bounds, $\delta_{C_r}\ge1/2$ and $d_P(v;A)\le a$ give $a/2\le D_A\le2a$, and
$|B|=\varrho D_A/2$ then gives $\kappa a\le\varrho_*a/4\le|B|\le a$. The bound on $N$
holds as $N\le2m/\epsilon$ and $a\ge|I'|\ge(1-2\epsilon)m$.

Since $\pi(I)=I$ and $\pi(T)=T$, the sets $V'$ and $I'$ are $\pi$-invariant.
Each local or packing rim-vertex set is therefore a union of cycles of $\pi$.

\paragraph{The fixed coefficient functions.}
For the rim-vertex set $A$ of each local tuple, \eqref{eq:completion:ordinary-domain-bounds} and
Theorem~\ref{thm:four:dense-spread}, with $r$ playing the role of $\ell$,
give a fractional $C_r$-decomposition $\lambda_A$ of $P[A]$ satisfying
$B_{\lambda}^{-1}|A|^{2-r}\le\lambda_A(C)\le B_{\lambda}|A|^{2-r}$ for all
$C\in\mathcal C_r(P[A])$.
If $r=3$, let $x\in X$ in a local tuple $(A,B;X,Y)$, and set $G_x:=P[A\cup\{x\}]$
and $a_x:=|A\cup\{x\}|$. By \eqref{eq:completion:ordinary-domain-bounds}, every vertex of
$G_x$ has more than $(\delta_{C_3}+10\alpha)|A|\ge(\delta_{C_3}+\alpha)a_x$ neighbors in
$A$, as $9\alpha|A|\ge2$. So Theorem~\ref{thm:four:dense-spread}, with $3$ playing the role of
$\ell$, gives a fractional $C_3$-decomposition $\omega_x$ of $G_x$ with
$2/(B_\lambda a_x)\le\omega_x(C)\le B_\lambda/(2a_x)$ for all $C\in\mathcal C_3(G_x)$.
For $vw\in E(P[N_P(x;A)])$, let $\lambda_{A,x}(vw):=\omega_x(xvw)$.
For $v\in N_P(x;A)$, the triangles of $G_x$ containing the edge $xv$ are the triangles
$xvw$ with $vw\in E(P[N_P(x;A)])$, so the weights $\lambda_{A,x}(vw)$ at $v$ sum to one.
Hence $\lambda_{A,x}$ is a perfect fractional matching of $P[N_P(x;A)]$. As
$|A|\le a_x\le2|A|$,
\begin{equation*}
 \frac{1}{B_\lambda|A|}\le\lambda_{A,x}(e)\le\frac{B_\lambda}{|A|}
 \qquad(e\in E(P[N_P(x;A)])).
\end{equation*}
As $\omega_{\rm est}\le1/B_\lambda$, the cycle and matching bounds
give the bounds on $\lambda_A$ and $\lambda_{A,x}$ in Lemma~\ref{lem:completion:ordinary-near:local}.

On the packing pair $(A,B)=(V',U')$,
Theorem~\ref{thm:four:dense-spread} likewise gives a fractional $C_r$-decomposition
$\lambda^{\rm pack}$ of $P[A]$, chosen as a function of $P[A]$ alone, with
$B_{\lambda}^{-1}|A|^{2-r}\le\lambda^{\rm pack}(C)\le B_{\lambda}|A|^{2-r}$ for every
$C\in\mathcal C_r(P[A])$. As $B_\lambda$ plays the role of $B_P$, $\lambda^{\rm pack}$ satisfies \eqref{eq:family:OF.A11}.
Let
\begin{equation*}
 w_0(W(C,u)):=
 \frac{\lambda^{\rm pack}(C)}{|B|(\varrho s)^{r-1}s^r}
 \quad(u\in B,\ C\in\mathcal C_r(P[A])\text{ $(3d,\pi)$-separated}).
\end{equation*}
This is the weighting in~\eqref{eq:family:OF.A12}, with $|B|$ and $\varrho s$
playing the roles of $M$ and $q$.
The bounds above give the hypotheses of
Lemma~\ref{lem:completion:ordinary-reference} on the graph, the sizes and the degrees,
for $(P[A],A,B,\pi|_A)$ playing the role of $(P,V,U,\pi)$, with $\delta_P/8$ and
$\varepsilon_*/16$ playing the roles of $\varepsilon_0$ and $\eta_*$, and
$\varrho s,s\ge q_*$. Its first conclusion, which does not involve $\mathcal B$,
gives $B_{\omega}^{-1}|A|^{1-r}\le w_0(W)\le B_{\omega}|A|^{1-r}$ for every
$W\in\mathcal W_r(P[A];F_{\pi,\le3d}[A])$, and $\omega_{\rm est}\le1/B_\omega$ gives
\eqref{eq:completion:ordinary-weight-bounds} with $n'=|A|$.

The functions $\lambda_A$, $\lambda_{A,x}$ and $w_0$ do not depend on $\mathcal B$, and
are those of Lemmas~\ref{lem:completion:ordinary-near:local}
and~\ref{lem:completion:ordinary-near:packing}.

\paragraph{Estimates for the random completion subgraph.}
The following events use an orientation $\vec P_{\rm el}$ of
$P_{\rm el}=P-E(F_{\pi,\le3d})$, which will be chosen before sampling.
The rim cut graphs are the bipartite representations of its
restrictions to the corresponding rim subgraphs.
Write $R_{\mathcal B},H_{\mathcal B}$ for the rim and spoke graphs
of the ordinary random completion subgraph $\mathcal B$.
For $e\in E(P_{\rm el})$, the rim-edge indicators $\ind_{\{e\in E(R_{\mathcal B})\}}$
are independent Bernoulli variables with mean $q=\varrho s$. They are jointly independent of the activation, start-color and label-color
variables that determine the spoke assignments.
Each spoke belongs to $H_{\mathcal B}$ with probability $s$.

Let $\mathcal E^+$ be the event that $\mathcal B$ has the following four properties,
with the coefficient functions fixed above and the restrictions of
$\vec P_{\rm el}$.
\begin{enumerate}[label=\textup{(\alph*)}]
\item\label{item:completion:ordinary-sample:balance}
$\max\{|b_{\mathcal B}^{I,J}(v)|,|b_{\mathcal B}^{T,W}(v)|\}\le\delta_{\rm sam}m/8$ for
every $v\in V$.
\item\label{item:completion:ordinary-sample:local}
On both local tuples, \eqref{eq:completion:ordinary-neighbourhoods},
\eqref{eq:protected:ordinary-local-loads} and, when $r=3$,
\eqref{eq:protected:ordinary-triangle-loads} hold for $\mathcal B$ with
$\varepsilon_*/8$ in place of $\varepsilon_*$.
\item\label{item:completion:ordinary-sample:packing}
In $\mathcal B[V'\cup U']$, we have $\widehat L_e=1\pm\varepsilon_*/16$ and
$d_{H_{\mathcal B}}(v;U')/n',\widehat I_e,\widehat T_{v,u,u'}\ge8\omega_{\rm est}$, for
the roots in \eqref{eq:protected:ordinary-full-data}.
\item\label{item:completion:ordinary-sample:cuts}
The four graphs in \eqref{eq:protected:ordinary-cut-data}, taken for $\mathcal B$,
satisfy the $(\omega_{\rm est},8\omega_{\rm est})$ large-cut condition.
\end{enumerate}
We show that $\Pr((\mathcal E^+)^c)\le N^{-1/2}/4$ for a suitable orientation.
Temporarily orient
every edge of $P_{\rm el}$ by an independent fair coin toss. Choose the tosses independently
of $(\ind_{\{e\in E(R_{\mathcal B})\}})_{e\in E(P_{\rm el})}$ and of the
activation, start-color and label-color variables, and denote the resulting orientation by
$\vec P_{\rm el}^{\rm rnd}$. Until the averaging step,
ordinary cut probabilities refer to this joint experiment.
On every domain, use the restriction of $\vec P_{\rm el}^{\rm rnd}$.
The orientations agree on the common edges of overlapping domains.
The corresponding sampling events need not be independent.

We bound $\Pr((\mathcal E^+)^c)$ domain by domain.
Lemma~\ref{lem:pr:rt1-realisation} gives the neighborhood and degree counts,
McDiarmid's inequality (Theorem~\ref{thm:prelim:bounded-differences}) with Lemma~\ref{lem:pr:wi-interactions}
the loads, Lemma~\ref{lem:completion:ordinary-reference} the packing estimates and
Lemma~\ref{lem:completion:ordinary-reference-cuts} the cuts.

Fix one of the two local tuples $(A,B;X,Y)$, and set
$a:=|A|$, $b:=|B|$ and $D_A:=2b/\varrho$. By
\eqref{eq:completion:ordinary-domain-bounds}, $\kappa a\le b\le a$ and
$|X|,|Y|\le N\le3a/\epsilon$. The set $A$ is $\pi$-invariant.
The paragraphs below on the vertex loads $Z^A_{v,J_0}$ and on the neighborhood
estimates use the tuple through the bounds $\kappa a\le b\le a$, $D_A\ge2\kappa a$,
$|X|,|Y|\le3a/\epsilon$ and $\lambda_A(C)\le B_\lambda a^{2-r}$. The proof of
Lemma~\ref{lem:completion:ordinary-absorbers} applies them to the tuple $(V,U;V,U)$ of
Setting~\ref{set:completion:ordinary-vortex}.

\paragraph{Ordinary local loads.}
For $v\in A$ and $J_0\subseteq Y$ with $1\le|J_0|\le2$, let $Z^A_{v,J_0}$ be the
potential load \eqref{eq:loads:ordinary-neighbourhood} for
$(R_{\mathcal B}[A],H_{\mathcal B}[A,Y])$, with $P[A]$, $F_{\pi,\le3d}[A]$ and $\lambda_A$
playing the roles of $P$, $F$ and $\lambda$, and with the coefficients
$\phi_{A,J_0}(C):=2\lambda_A(C)/(D_Aq^rs^{|J_0|(r-1)})$ of
\eqref{eq:loads:ordinary-coefficients}.
The sum runs over the cycles $C\in\mathcal C_r(P[A])$ through $v$ with $(3d,\pi)$-separated
vertex sets, as these are the vertex sets independent in $F_{\pi,\le3d}[A]$. For such a cycle $C$,
the product in \eqref{eq:loads:ordinary-neighbourhood} consists of the indicators that the $r$
edges of $C$ belong to $R_{\mathcal B}$ and that the $|J_0|(r-1)$ spokes from $V(C)\setminus\{v\}$
to $J_0$ belong to $H_{\mathcal B}$. As $V(C)$ is $(3d,\pi)$-separated, these spokes are all
present with probability $s^{|J_0|(r-1)}$, independently of the $r$ edge indicators.
Thus, for every $v\in A$ and $J_0\subseteq Y$ with $1\le|J_0|\le2$,
the expectation is
\begin{equation*}
 \ell^A_v
 =\frac2{D_A}\sum_{\substack{C\ni v\\C\text{ $(3d,\pi)$-separated}}}
             \lambda_A(C).
\end{equation*}

\paragraph{Triangle endpoint loads and concentration of all loads.}
When $r=3$, fix $x\in X$ and let
$P_x^{\rm el}:=N_P(x;A)\setminus N_{F_{\pi,\le3d}}(x)$ and
$\mathcal E_x:=E(P[P_x^{\rm el}])\setminus E(F_{\pi,\le3d})$.
We use~\eqref{eq:loads:triangular-endpoints} with
\begin{equation*}
 \phi_x(u,v,w):=\frac{\lambda_{A,x}(vw)}{|B|q^2s^3}
 \qquad(u\in B,\ vw\in\mathcal E_x),
\end{equation*}
where $\lambda_{A,x}$ is fixed above.
In these sums we test $e\in E(R_{\mathcal B}[A\cup\{x\}])$ for each
required rim edge $e$ and $yu\in E(H_{\mathcal B}[A\cup\{x\},B])$ for each required spoke $yu$.
For each $vw\in\mathcal E_x$, the vertices $x,v,w$ span a triangle
in $P$ and are pairwise $(3d,\pi)$-separated, even when $x\notin A$.
In $Z_{x,v}$ the free vertices are $w\in A,u\in B$, and the
indicator of the root rim edge $xv$ is omitted.
Lemma~\ref{lem:interval:raw-law} gives probability $s^3$ for the
three spokes at $u$. The two distinct remaining rim edges have
probability $q^2$, independently of those spokes.
In $Z_{x,u}$ the free vertices are the endpoints of the unordered
edge $vw$, counted once. The indicator of the root spoke $xu$ is omitted, and the
three rim edges and two spokes have probability $q^3s^2$. Thus
\begin{equation*}
 \mathbb EZ_{x,v}=\sum_{w:vw\in\mathcal E_x}\lambda_{A,x}(vw)=m_{x,v},
 \qquad
 \mathbb EZ_{x,u}=\frac q{bs}
             \sum_{vw\in\mathcal E_x}\lambda_{A,x}(vw)=m_{x,u}.
\end{equation*}
Set $C_{\rm conc}:=\max\{4,rB_\lambda\kappa^{-1}q_*^{2-3r}\}$.
For fixed roots in $Z^A_{v,J_0}$, every rim edge or spoke whose
indicator occurs in the sum has a free endpoint, since the root
spokes are omitted. At most $3a$ such edges have exactly one free endpoint and at most
$a^2$ have two. As $D_A\ge2\kappa a$ and $q,s\ge q_*$, we have
$\phi_{A,J_0}(C)\le B_\lambda\kappa^{-1}q_*^{2-3r}a^{1-r}$, and the indicator of a fixed edge
with one or two free endpoints occurs in the products of at most $ra^{r-2}$ or $ra^{r-3}$
cycles $C\in\mathcal C_r(P[A])$ through $v$, respectively. So, in $Z^A_{v,J_0}$, the cycles
whose products contain the indicator of any one of these edges have total coefficient at most
$C_{\rm conc}/a$ and $C_{\rm conc}/a^2$, respectively.
For $Z_{x,v},Z_{x,u}$, at most $4a$ edges have one free endpoint and at most $a^2$ have
two, and $b\ge\kappa a$ gives $\phi_x\le B_\lambda\kappa^{-1}q_*^{-5}a^{-2}\le C_{\rm conc}a^{-2}$,
so the same bounds hold.
By the independence of the rim-edge indicators and~\ref{item:ordinary-law:S3}, each
membership indicator depends on at most $4d+3$ independent coordinates, and changing one
coordinate affects at most $4d+3$ indicators.
Lemma~\ref{lem:pr:wi-interactions}, with $C_{\rm conc}$ and $4d+3$ playing the roles
of $C$ and $B$, therefore gives bounded-difference constants whose squared sum
is at most $C_{\rm bd}/a$ for each of these sums, where
$C_{\rm bd}:=2C_{\rm conc}^3(4d+3)^3$.
McDiarmid's bounded-differences inequality
(Theorem~\ref{thm:prelim:bounded-differences}), with $\varepsilon_*/16$ playing the role
of $t$, then gives simultaneously
\begin{equation*}
  Z^A_{v,J_0}=\ell_v^A\pm \varepsilon_*/16\quad(v\in A,\ J_0\subseteq Y,\ 1\le|J_0|\le2),
\end{equation*}
and, when $r=3$,
\begin{equation*}
 Z_{x,v}=m_{x,v}\pm \varepsilon_*/16\quad(x\in X,\ v\in P_x^{\rm el}),\qquad
 Z_{x,u}=m_{x,u}\pm \varepsilon_*/16\quad(x\in X,\ u\in B),
\end{equation*}
with failure probability at most
$44\epsilon^{-2}a^3\exp(-\varepsilon_*^2a/(128C_{\rm bd}))$.
Indeed, each of these sums deviates from its expectation by at least $\varepsilon_*/16$
with probability at most $2\exp(-\varepsilon_*^2a/(128C_{\rm bd}))$, and as
$|X|,|Y|\le3a/\epsilon$, there are at most $a(|Y|+1)^2+|X|(a+|B|)\le22a^3/\epsilon^2$
choices of roots.
The union includes roots whose omitted edge or spoke is absent
from $\mathcal B$.
The singleton loads and triangle loads give the loads in
\ref{item:completion:ordinary-sample:local}.
These estimates have targets $\ell_v^A,m_{x,v},m_{x,u}$.

\paragraph{Ordinary neighborhood estimates.}
We apply Lemma~\ref{lem:pr:rt1-realisation} with $r+6$ and $\varepsilon_*/8$ playing the
roles of $h$ and $\varepsilon$. We count vertices in $A$
for rim roots in $X$ and hub roots in $Y$, and we count common spoke
neighbors in $B$ for roots in $X$. The instances with $|S|\le k_r$ and
$|J_0|\le2$, where $k_3=4$, $k_4=3$ and $k_r=2$ for $r\ge5$, give the first bound in
\eqref{eq:completion:ordinary-neighbourhoods} for $\mathcal B$ with error $(\varepsilon_*/8)a$. The
instances with a $(3d,\pi)$-separated set $S\subseteq X$ of size at most $r+6$ give the
second bound with error $(\varepsilon_*/8)|B|$.

For this fixed tuple $(A,B;X,Y)$, there are at most
$(|X|+1)^{k_r}(|Y|+1)^2+(|X|+1)^{r+6}\le2(4a/\epsilon)^{r+6}$ instances, and each counts
in a set of size at least $\kappa a$. Hence the probability that any of these
neighborhood estimates fails is at most
$4(4a/\epsilon)^{r+6}\exp(-c_{r+6,d}\varepsilon_*^2\kappa a/64)$.

\paragraph{Ordinary estimates for approximate packing and large-cut bounds on $(I,J)$.}
Let $(A,B):=(V',U')$ and $a:=|A|=n'$.
As $\pi(A)=A$, the restriction $\mathcal B[A\cup B]$ is the ordinary random completion subgraph on
$(P[A],A,B,\pi|_A)$ with parameters $\varrho,s,d,(a_u)_{u\in B},(b_u)_{u\in B}$, as
noted at the beginning of this section.
We apply Lemma~\ref{lem:completion:ordinary-reference} to this random completion subgraph, with
$\lambda^{\rm pack}$, $\delta_P/8$ and $\varepsilon_*/16$ playing the
roles of $\lambda$, $\varepsilon_0$ and $\eta_*$. Its remaining hypotheses hold as verified above.
On $\mathcal B[A\cup B]$, the lemma gives
$\widehat L_e=1\pm\varepsilon_*/16$ with the fixed weighting $w_0$, and
$a^{-1}d_{H_{\mathcal B}}(v;B),\widehat I_e,\widehat T_{v,u,u'}\ge\beta_{\rm pack}
\ge8\omega_{\rm est}$.
Here $\widehat I_e$ and $\widehat T_{v,u,u'}$ are the normalized
counts in~\eqref{eq:loads:ordinary-potential-isolators} and
\eqref{eq:loads:ordinary-potential-transfers}, used for rim-load
and spoke-load correction, respectively.
This is \ref{item:completion:ordinary-sample:packing}.

As $\pi(I)=I$, likewise $\mathcal B[I\cup J]$ is the ordinary random completion subgraph on
$(P[I],I,J,\pi|_I)$ with the restricted arrays.
By \eqref{eq:protected:geometry:ordinary} and
\eqref{eq:family:protected-profiles:ordinary}, $\kappa m\le|J|\le m$ and
$\delta(P[I])>(\delta_{C_r}+10\alpha)m\ge(1/2+\alpha)m$.
We apply Lemma~\ref{lem:completion:ordinary-reference-cuts} to the packing pair and to
$(I,J)$.
On each pair, the edges of the restricted orientation have
independent fair directions, independent of all the variables that define the
random completion subgraph.
As $\omega_{\rm est}\le\min\{\delta_{\rm cut},h_{\rm cut}/4\}$, the lemma gives a cut
coefficient $2h_{\rm cut}\ge8\omega_{\rm est}$ on both pairs,
which gives \ref{item:completion:ordinary-sample:cuts}.
Decreasing the first parameter $\delta$ in \eqref{eq:cuts:large}
can only reduce the family of pairs of sets for which the
inequality is required.
On the packing pair, the packing and cut estimates fail with probability at most
$2a^{-20}$, and on $(I,J)$ the cut estimates fail with probability at most
$m^{-20}$, by
\eqref{eq:prob:lem:reference:ordinary-numerical} and
\eqref{eq:prob:lem:family:ordinary-cut-bounds}.

\paragraph{Balances and the total failure probability.}
Let $(A,B)$ be $(I,J)$ or $(T,W)$. For every $v\in V$, the sampling law gives
$\mathbb E d_{R_{\mathcal B}}(v;A)=q\,d_{P_{\rm el}}(v;A)$ and
$\mathbb E d_{H_{\mathcal B}}(v;B)=s|B|$. Since $\Delta(F_{\pi,\le3d})\le6d$,
\eqref{eq:family:protected-profiles:ordinary} gives
\begin{equation*}
 |\mathbb E(d_{R_{\mathcal B}}(v;A)-2d_{H_{\mathcal B}}(v;B))|
 \le q\bigl(|d_P(v;A)-2|B|/\varrho|+6d\bigr)\le\delta m+6d\le\delta_{\rm sam}m/64.
\end{equation*}
Here $\delta\le\delta_{\rm sam}/128$ and $6d\le\delta_{\rm sam}m/128$.

A degree into a set of at most $\delta_{\rm sam}m/64$ elements differs from its expectation
by at most $\delta_{\rm sam}m/64$. For the other sets among $I$, $J$, $T$ and $W$, the two
degrees are the singleton counts
$d_{R_{\mathcal B}}(v;A)=|N_V^{\rm ord}(A;\{v\},\varnothing)|$ and
$d_{H_{\mathcal B}}(v;B)=|N_U^{\rm ord}(B;\{v\})|$, and we
apply Lemma~\ref{lem:pr:rt1-realisation} as in the neighborhood estimates, with
$1$ and $\delta_{\rm sam}/64$ playing the roles of $h$ and $\varepsilon$, to the family of these
sets and all $v\in V$, fixed before sampling. Since $|A|,|B|\le m$, in all cases
$d_{R_{\mathcal B}}(v;A)=\mathbb E d_{R_{\mathcal B}}(v;A)\pm \delta_{\rm sam}m/64$ and $d_{H_{\mathcal B}}(v;B)=\mathbb E d_{H_{\mathcal B}}(v;B)\pm \delta_{\rm sam}m/64$,
with total failure probability at most
$8N\exp(-c_{1,d}\delta_{\rm sam}^3m/64^3)$,
where $c_{1,d}>0$ is the constant from Lemma~\ref{lem:pr:rt1-realisation}.
When these bounds hold, each balance in \ref{item:completion:ordinary-sample:balance}
has absolute value at most
$(1/64+3/64)\delta_{\rm sam}m<\delta_{\rm sam}m/8$.

The rim-vertex sets of the two local tuples and of the packing pair have at least
$\epsilon N/4$ elements, and $m\ge\epsilon N/2$.
So the preceding bounds, including the union over all roots in the lists above, give
$\Pr((\mathcal E^+)^c)\le C_{\rm fail}N^{-1}$, where $C_{\rm fail}$ depends only on
$r,d,\epsilon,\kappa,q_*,B_\lambda,\varepsilon_*$ and $\delta_{\rm sam}$. As $1/N\ll1/d,\delta$, we have $C_{\rm fail}N^{-1}\le N^{-1/2}/4$.
This bounds the failure probability under
the joint law of the random completion subgraph and $\vec P_{\rm el}^{\rm rnd}$.
For any orientation $\vec P'$ of $P_{\rm el}$, write
$\mathcal E^+(\vec P')$ for the event defined above using the
restrictions of $\vec P'$. Independence of $\mathcal B$ and the auxiliary
orientation gives
\begin{equation*}
 \mathbb E\left[
  \Pr\left(\mathcal E^+(\vec P_{\rm el}^{\rm rnd})^c
                 \,\middle|\,\vec P_{\rm el}^{\rm rnd}\right)\right]
 \le N^{-1/2}/4.
\end{equation*}
So there is an orientation $\vec P_{\rm el}$ for which
$\mathcal E^+(\vec P_{\rm el})$ holds with probability at least
$1-N^{-1/2}/4$ over the random completion subgraph. We fix this orientation. It is the
orientation of Lemma~\ref{lem:completion:ordinary-near:balance}, and all subsequent probabilities are taken over the
random completion subgraph.

\paragraph{From the random completion subgraph to the completion hosts.}
Fix an outcome in $\mathcal E^+$, and let $\mathcal R$ be as in
Lemma~\ref{lem:completion:ordinary-near:balance}. By
\eqref{eq:completion:ordinary-domain-bounds} and the bounds on the coefficient
functions, the two local tuples and the packing pair satisfy the assumptions of
Section~\ref{subsec:completion:ordinary-comparisons} with $\kappa$, $q_*$, $B_\lambda$
and $B_\omega$. So \eqref{eq:completion:ordinary-comparison-summary} applies with
$\mathcal B$ and $\mathcal R$ playing the roles of $\mathcal Q$ and
$\widetilde{\mathcal Q}$, with $\gamma N$ playing the role of $u_{\rm ch}$ and with the
constant $C_{\rm ch}$. Both graphs use the coefficient functions fixed above and the
restrictions of the fixed orientation, and each sum is compared at all its roots, also
when a root edge or spoke is absent. As $C_{\rm ch}=C_{\rm inc}/2$, $|V'|\ge N/2$ and
$|I'|\ge\epsilon N/4$, the bounds in \eqref{eq:completion:ordinary-comparison-summary}
on $(V,U;V,U)$ and on $(V',U')$, including the loss
in the large-cut coefficients on $(V',U')$, are at most $C_{\rm inc}\gamma$, and
those on $(I',J';V',U')$ are at most
$C_{\rm ch}\gamma N/|I'|\le2C_{\rm inc}\gamma/\epsilon$.

For the restricted balances, let $v\in V$, and consider the
restrictions to $(I,J)$ and to $(T,W)$. Every rim edge or spoke
counted in these balance differences at $v$ has an endpoint in $I\cup J$,
so by \eqref{eq:completion:ordinary-step:close} the differences change by at most
$2\sigma N\le(4\sigma/\epsilon)m$. Hence
they are at most $(\delta_{\rm sam}/8+4\sigma/\epsilon)m\le\eta_{\rm bal}m$
in absolute value. If $v\in I$, all these rim edges and spokes lie in
$I\cup J$, where $\mathcal R$ and $\mathcal B$ agree, so the bound
$\delta_{\rm sam}m/8\le\delta_{\rm bal}m$ remains. This is
\eqref{eq:protected:ordinary-reference-errors}.
On both local tuples, the errors of the normalized neighborhood counts and of the
local loads are at most $\varepsilon_*/8+2C_{\rm inc}\gamma/\epsilon\le\varepsilon_*$,
and the targets $\ell_v^A$, $m_{x,v}$, $m_{x,u}$ are unchanged. This gives the
properties in Lemmas~\ref{lem:completion:ordinary-near:nbhd} and~\ref{lem:completion:ordinary-near:local}.
On $(V',U')$ we have $\widehat L_e=1\pm(\varepsilon_*/16+C_{\rm inc}\gamma)$, and the
normalized spoke degree, $\widehat I_e$, $\widehat T_{v,u,u'}$ and the large-cut
coefficients of both cut graphs are at least
$8\omega_{\rm est}-C_{\rm inc}\gamma\ge4\omega_{\rm est}$. The cut
graphs on $(I,J)$ depend only on
$\mathcal R[I\cup J]=\mathcal B[I\cup J]$, so they keep the coefficient
$8\omega_{\rm est}\ge2\omega_{\rm est}$. This gives
\eqref{eq:protected:ordinary-full-data} and \eqref{eq:protected:ordinary-cut-data}.
All these inequalities hold by \eqref{eq:completion:ordinary-proof-hierarchy}.
The potential sums in \eqref{eq:protected:ordinary-full-data} are defined for
$\mathcal R[V'\cup U']$, as $\mathcal R$ is an ordinary completion host,
$\delta_{C_r}>0$ and $V'\supseteq I'\ne\varnothing$, and the family $\mathcal W_r(P[V'];F_{\pi,\le3d}[V'])$ of
Lemma~\ref{lem:completion:ordinary-near:packing} is that of
Section~\ref{gls:potential-ordinary-wheel-loads-and-configuration-counts} for the roles stated there, since a set is
$(3d,\pi)$-separated if and only if it is independent in $F_{\pi,\le3d}$.
As $\Pr(\mathcal E^+)\ge1-N^{-1/2}/4$, this proves the four lemmas
(Lemmas~\ref{lem:completion:ordinary-near:balance}--\ref{lem:completion:ordinary-near:packing}).
\end{proof}

\begin{proof}[Proof of Lemma~\ref{lem:completion:ordinary-vortex}]
We work in Setting~\ref{set:completion:ordinary-vortex}. As
$D\ge(\delta_{C_r}+\alpha_0)n\ge(1/2+\alpha_0)n$ and $D<n$, we have $\alpha_0<1/2$.
By \eqref{eq:completion:ordinary-vortex-hierarchy}, we may
choose $\delta$, $\sigma$ and $\gamma$ with $\beta\le\delta$ and
$\zeta_{\rm rem}\le\sigma$ that satisfy
\eqref{eq:completion:ordinary-step-hierarchy}. As $1/m_*\ll1/d,\chi,\beta$, we
may assume that every integer $N\ge m_*/2$ satisfies the condition $1/N\ll1/d,\delta$ of
Setting~\ref{set:completion:ordinary-step}, and that $2(m_*/2)^{-1/2}\le\chi$.
Write $n_i:=|V_i|$, $u_i:=|U_i|$ and $D_i:=2u_i/\varrho$, set
$V_{\ell+1}:=U_{\ell+1}:=\varnothing$ and $n_{\ell+1}:=u_{\ell+1}:=D_{\ell+1}:=0$, and
write $\mathcal B_i:=\mathcal B[V_i\cup U_i]$ for $0\le i\le\ell+1$, so that
$\mathcal B_0=\mathcal B$ and $\mathcal B_\ell=\mathcal B[Z]$.

\paragraph{The levels of the vortex.}
Fix $0\le i<\ell$. We verify the assumptions of Setting~\ref{set:completion:ordinary-step} with
$(P[V_i],V_i,U_i,\pi|_{V_i})$, $(V_{i+1},U_{i+1})$, $(V_{i+2},U_{i+2})$, $n_i$ and
$\mathcal B_i$ playing the roles of $(P,V,U,\pi)$, $(I,J)$, $(T,W)$, $N$ and $\mathcal B$,
with the same $\varrho$, $s$ and $d$ and with the arrays $(a_u,b_u)_{u\in U_i}$.

Since $2u_0=\varrho D\le n$, induction gives
$2u_{i+1}=2\lfloor\epsilon u_i\rfloor \le\lfloor2\epsilon u_i\rfloor\le\lfloor\epsilon n_i\rfloor=n_{i+1}$.
As $D/n\ge1/2+\alpha_0$, \eqref{eq:family:real-centres} for $i\ge1$ and $D_0=D$ give
$u_i\ge(\varrho/2)(1/2-\beta)n_i\ge\varrho_*n_i/8$,
using $\beta<1/80$.
Since $n_{i+1}=\lfloor\epsilon n_i\rfloor\ge1$ and
$n_{i+2}+u_{i+2}\le3n_{i+2}/2$, we obtain
\begin{equation*}
  \varrho_*n_i/8\le u_i\le n_i/2,\qquad
 \epsilon n_i/2\le n_{i+1}\le\epsilon n_i,\qquad
 n_{i+2}+u_{i+2}\le2\epsilon n_{i+1}\quad(0\le i<\ell).
\end{equation*}
The first bound also holds at $i=\ell$, and the last includes the appended
empty pair. These give the size conditions
\eqref{eq:protected:geometry:ordinary} at level $i$.

For $j\in\{i,i+1,i+2\}\cap[1,\ell]$ and $v\in V_i$,
we have $v\in V_{\max\{0,j-2\}}$, so \eqref{eq:family:real-centres} gives
$d_P(v;V_j)=D_j\pm \beta n_j$.
The errors at level zero and at the empty level are zero.
As $\beta\le\delta$ and $n_{i+2}\le n_{i+1}$, these are the three estimates in
\eqref{eq:family:protected-profiles:ordinary} at level $i$. For $j\in\{i,i+1\}$
with $j\ge1$, \eqref{eq:family:real-centres} also gives
\begin{equation*}
 d_P(v;V_j)\ge(D/n-2\beta)n_j
 \ge(\delta_{C_r}+\alpha_0-2\beta)n_j\ge(\delta_{C_r}+\alpha_0/2)n_j,
\end{equation*}
and $d_P(v;V_0)=D\ge(\delta_{C_r}+\alpha_0)n$.
Every cycle of $\pi|_{V_i}$ is a cycle of $\pi$, so $L_{\pi|_{V_i}}\ge L_\pi>10d$, and
$\pi$ preserves $V_{i+1}$ and $V_{i+2}$. By (V1) of Definition~\ref{gls:vortex},
$\epsilon n_{\ell-1}\ge n_\ell\ge\epsilon m_*/2$, so $n_i\ge n_{\ell-1}\ge m_*/2$.
Finally, as $\pi(V_i)=V_i$, the restriction $\mathcal B_i$ is the ordinary random completion
subgraph on $(P[V_i],V_i,U_i,\pi|_{V_i})$ with parameters
$\varrho,s,d,(a_u)_{u\in U_i},(b_u)_{u\in U_i}$, as noted at the beginning of this
section.

\paragraph{The iteration.}
By the ordinary cover-down step (Lemma~\ref{lem:completion:ordinary-cover-down}), applied at every level
$0\le i<\ell$, and the union bound, its conclusion holds at all these levels with
probability at least $1-\sum_{i<\ell}n_i^{-1/2}$. Since $n_{i+1}\le\epsilon n_i$ and
$\epsilon<1/4$, this sum is at most $2n_{\ell-1}^{-1/2}\le2(m_*/2)^{-1/2}\le\chi$.
Fix such an outcome, and let $\mathcal Q$ be as in
Lemma~\ref{lem:completion:ordinary-vortex}. Let $\mathcal R_0:=\mathcal Q$. By
\eqref{eq:completion:ordinary-vortex:input},
$\Delta_*(\mathcal R_0\triangle\mathcal B_0)\le\zeta_{\rm rem}n\le\sigma n\le\gamma n$
and $\mathcal R_0[V_1\cup U_1]=\mathcal B_1$. So $\mathcal R_0$ satisfies
\eqref{eq:completion:ordinary-step:close} at level $0$.

Let $0\le i<\ell$, and suppose that $\mathcal R_i$ is an $r$-wheel-divisible ordinary
completion host on $(P[V_i],V_i,U_i,\pi|_{V_i})$ with separation parameter $d$ that satisfies
\eqref{eq:completion:ordinary-step:close} at level $i$, that is,
\begin{equation*}
 \Delta_*(\mathcal R_i\triangle\mathcal B_i)\le\gamma n_i,\qquad
 \Delta_*\bigl(\operatorname{star}(\mathcal R_i\triangle\mathcal B_i;
 V_{i+1}\cup U_{i+1})\bigr)\le\sigma n_i,\qquad
 \mathcal R_i[V_{i+1}\cup U_{i+1}]=\mathcal B_{i+1}.
\end{equation*}
Lemma~\ref{lem:completion:ordinary-cover-down} gives a packing $\mathcal P_i$ of
ordinary $r$-wheels in $\mathcal R_i$ and an $r$-wheel-divisible extended subgraph
$\mathcal R_{i+1}\subseteq\mathcal R_i[V_{i+1}\cup U_{i+1}]=\mathcal B_{i+1}$ on
$(V_{i+1},U_{i+1})$, formed by the rim edges and spokes of $\mathcal R_i$ in no wheel
of $\mathcal P_i$, such that
\begin{equation*}
 \Delta_*(\mathcal B_{i+1}-\mathcal R_{i+1})\le\gamma n_{i+1},\qquad
 \Delta_*\bigl(\operatorname{star}(\mathcal B_{i+1}-\mathcal R_{i+1};
 V_{i+2}\cup U_{i+2})\bigr)\le\sigma n_{i+1},\qquad
 \mathcal R_{i+1}[V_{i+2}\cup U_{i+2}]=\mathcal B_{i+2}.
\end{equation*}
If $i+1<\ell$, then $\mathcal R_{i+1}$ is an extended subgraph of
$\mathcal R_i$ on $(V_{i+1},U_{i+1})$, and $\pi(V_{i+1})=V_{i+1}$, so it is an ordinary
completion host on $(P[V_{i+1}],V_{i+1},U_{i+1},\pi|_{V_{i+1}})$ with separation
parameter $d$. As
$\mathcal R_{i+1}\triangle\mathcal B_{i+1}=\mathcal B_{i+1}-\mathcal R_{i+1}$, it
satisfies \eqref{eq:completion:ordinary-step:close} at level $i+1$.

After the last step, $L:=\mathcal R_\ell\subseteq\mathcal B_\ell=\mathcal B[Z]$ is
$r$-wheel-divisible, and the union of $\mathcal P_0,\ldots,\mathcal P_{\ell-1}$
decomposes $\mathcal R_0-L$ into ordinary $r$-wheels.
\end{proof}

\begin{proof}[Proof of Lemma~\ref{lem:completion:ordinary-absorbers}]
We work in Setting~\ref{set:completion:ordinary-vortex}, with the constants fixed at
the beginning of this subsection. As in the preceding proof, $\alpha_0<1/2$. By
\eqref{eq:completion:ordinary-vortex-hierarchy} and the conditions on $n$, $M_{\rm abs}$ and
$m_*$ in Setting~\ref{set:completion:ordinary-vortex}, we may choose
$\varepsilon_*$ with
\begin{equation*}
 \epsilon\ll\varepsilon_*
 \ll\eta_{\rm abs},\epsilon_{\rm abs},\varepsilon_{\rm ext},\varepsilon_{\rm fac},
 1/C_{\rm fac},\alpha_0,\varrho_*,s_*,1/r,
\end{equation*}
and we may assume that $M_*:=M_{\rm abs}$ satisfies
\begin{equation}
 1/n\ll1/M_*\ll1/m_*\ll1/d,\varepsilon_*.
 \label{eq:completion:ordinary-order-hierarchy}
\end{equation}
Let $M_{\rm one}$ be the integer $M$ of Theorem~\ref{thm:new:ordinary-relative-absorber}
with $\beta_{\rm abs}$, $a_{\rm fac}$, $B_{\rm fac}$ and $2m_*$ playing the roles of
$\beta$, $a_*$, $B_\omega$ and $m_0$, and set $N_*:=M_{\rm one}+2m_*$ and $K_*:=2^{m_*^2}$.

Since $2|U|=\varrho D\le n$, (V1) and (V2) of Definition~\ref{gls:vortex} give
$2|U_\ell|\le|V_\ell|<m_*$ by induction,
so every extended subgraph of $\mathcal B[Z]$ has
fewer than $2m_*$ vertices. Let
$\mathcal L:=\{L\subseteq\mathcal B[Z]:L\text{ is }r\text{-wheel-divisible}\}$.
Each $L\in\mathcal L$ is determined by its vertex set in $V_\ell\cup U_\ell$ and its edge
set among the at most $\binom{n_\ell}2+n_\ell u_\ell$ rim edges and spokes of
$\mathcal B[V_\ell\cup U_\ell]$, so $|\mathcal L|\le2^{n_\ell^2+n_\ell}\le K_*$.

\paragraph{Estimates on $(V,U)$.}
As $\delta(P)=D\ge(\delta_{C_r}+\alpha_0)n$, Theorem~\ref{thm:four:dense-spread}, with
$r$ playing the role of $\ell$, gives a fractional $C_r$-decomposition $\lambda_V$ of $P$
with $B_\lambda^{-1}n^{2-r}\le\lambda_V(C)\le B_\lambda n^{2-r}$ for all
$C\in\mathcal C_r(P)$. Set $q:=\varrho s$ and $D_V:=D$. For $v\in V$ and
$J_0\subseteq U$ with $|J_0|=2$, let $Z^V_{v,J_0}$ be the potential vertex load
\eqref{eq:loads:ordinary-neighbourhood} for $(R_{\mathcal B},H_{\mathcal B})$ with the
coefficients $\phi_{J_0}$ of \eqref{eq:loads:ordinary-coefficients}, and $\ell^V_v$ the
target there, with $\lambda_V$, $D_V$ and $F_{\pi,\le3d}$ playing the roles of $\lambda$, $D_A$
and $F$.
Let $\mathcal E_{\rm amb}$ be the event that $\mathcal B$ satisfies
\eqref{eq:completion:ordinary-neighbourhoods} on $(A,B;X,Y)=(V,U;V,U)$ with
$\varepsilon_*/8$ in place of $\varepsilon_*$ and with $P_{\rm el}=P-E(F_{\pi,\le3d})$,
and
\begin{equation*}
  Z^V_{v,J_0}=\ell^V_v\pm \varepsilon_*/8
 \qquad(v\in V,\ J_0\subseteq U,\ |J_0|=2).
\end{equation*}
Here $\kappa n\le|U|\le n$ and $D\ge2\kappa n$, as $|U|=\varrho D/2$ and
$n/2\le D<n$. So the expectation and concentration bounds for the vertex loads and the neighborhood
estimates in the proof of
Lemmas~\ref{lem:completion:ordinary-near:balance}--\ref{lem:completion:ordinary-near:packing}
apply to the tuple $(V,U;V,U)$, with $n$, $D$ and $\lambda_V$ playing the roles of $a$,
$D_A$ and $\lambda_A$. They give
$\Pr(\mathcal E_{\rm amb}^c)\le n^{-12}$ for sufficiently large $n$.

\paragraph{Absorbers in $\mathcal B$.}
Fix an outcome in $\mathcal E_{\rm amb}$.
By Definition~\ref{def:ordinary-local-reference}, every edge $xy$ of $R_{\mathcal B}$
satisfies $\operatorname{dist}_\pi(x,y)>3d$, as
Theorem~\ref{thm:new:ordinary-relative-absorber} requires. These edges lie in $P$, so
$R_{\mathcal B}\subseteq P_{\rm el}$, as Lemmas~\ref{lem:completion:local-extensions}
and~\ref{lem:completion:ordinary-local-factor} require.
We apply Lemma~\ref{lem:completion:local-extensions} with $V$, $U$ and $\varepsilon_*/8$
playing the roles of $A$, $B$ and $\varepsilon$. Its hypotheses hold on
$\mathcal E_{\rm amb}$: $d_P(v;V)=D\ge(\delta_{C_r}+\alpha)n$, and its
neighborhood hypotheses are the neighborhood estimates in $\mathcal E_{\rm amb}$. It gives
\begin{equation*}
  |V\cap N_{R_{\mathcal B}}(S)\cap N_{H_{\mathcal B}}(J_0)|
 \ge\beta_{\rm ext}n
 \quad(S\subseteq V,\ J_0\subseteq U,\ |S|\le k_r,\ |J_0|\le2),
\end{equation*}
and $|U\cap N_{H_{\mathcal B}}(S)|\ge\beta_{\rm ext}|U|
\ge\kappa\beta_{\rm ext}n$ for every $(3d,\pi)$-separated
$S\subseteq V$ with $|S|\le r+6$.
As $\beta_{\rm abs}\le\kappa\beta_{\rm ext}\le\beta_{\rm ext}$, these give
\ref{item:ordinary-relative-absorber:row} and
\ref{item:ordinary-relative-absorber:hub} of
Theorem~\ref{thm:new:ordinary-relative-absorber} with $\beta_{\rm abs}$ playing the role
of $\beta$.

For distinct $u,u'\in U$, recall from Definition~\ref{gls:common-ordinary-cycle-weights-and-absorber-counts},
for the pair $(R_{\mathcal B},H_{\mathcal B})$, the family $\mathcal C_{u,u'}$ of $(3d,\pi)$-separated
$r$-cycles in $R_{\mathcal B}[N_{H_{\mathcal B}}(\{u,u'\})]$.
We apply Lemma~\ref{lem:completion:ordinary-local-factor} with the following
objects and parameters.
\begin{center}
\begin{tabular}{r|cccccc}
object/parameter & $V$ & $\{u,u'\}$ & $R_{\mathcal B}$ & $H_{\mathcal B}[V,\{u,u'\}]$ & $F_{\pi,\le3d}$ & $\lambda_V$\\\hline
playing the role of & $A$ & $J$ & $R$ & $H$ & $F$ & $\lambda$
\end{tabular}

\smallskip
\begin{tabular}{r|ccccc}
object/parameter & $D$ & $\varrho s$ & $0$ & $\varepsilon_*/8$ & $\varepsilon_*/8$\\\hline
playing the role of & $D_A$ & $q$ & $\delta$ & $\varepsilon$ & $\xi$
\end{tabular}
\end{center}
With these roles, the family $\mathcal C_J$ of
Lemma~\ref{lem:completion:ordinary-local-factor} is $\mathcal C_{u,u'}$,
since a set is $(3d,\pi)$-separated if and only if it is independent in $F_{\pi,\le3d}$.
Its hypotheses hold on $\mathcal E_{\rm amb}$: $n/2\le D<n$, the degree condition
holds with $0$ playing the role of $\delta$ as $P$ is $D$-regular,
$\varrho s,s\in[q_*,1]$, $\Delta(F_{\pi,\le3d})\le6d\le\varepsilon_{\rm fac}n$,
$B_\lambda^{-1}n^{2-r}\le\lambda_V(C)\le B_\lambda n^{2-r}$, and its neighborhood and
load hypotheses are the estimates in $\mathcal E_{\rm amb}$, with error $\varepsilon_*/8$.
The neighborhood estimates with $S=\varnothing$ and $J_0=\{u,u'\}$ also give
$|N_{H_{\mathcal B}}(\{u,u'\})|\ge(s^2-\varepsilon_*/8)n\ge s_*^2n/2$.

The cycle weighting of Lemma~\ref{lem:completion:ordinary-local-factor} on
$\mathcal C_{u,u'}$ is
\begin{equation*}
 \phi_{u,u'}(C):=\frac{2\lambda_V(C)}{D(\varrho s)^r s^{2(r-1)}}.
\end{equation*}
It satisfies $B_{\rm fac}^{-1}n^{1-r}\le\phi_{u,u'}(C)
\le B_{\rm fac}n^{1-r}$ for every $C\in\mathcal C_{u,u'}$ and
\begin{equation*}
 \sum_{\substack{C\in\mathcal C_{u,u'}\\v\in V(C)}}\phi_{u,u'}(C)
 =1\pm\bigl(6C_{\rm fac}d/n+\varepsilon_*/8\bigr)
 \quad(v\in N_{H_{\mathcal B}}(\{u,u'\})).
\end{equation*}
For the ordinary $r$-cycle absorber templates $\mathfrak T_r$,
the lemma also gives
\begin{equation*}
 |\mathcal A_{\mathcal C_{u,u'}}^{\mathfrak T_r}(X)|
 \ge a_{\rm fac}n^{r^2}
 \qquad(X\in\tbinom{N_{H_{\mathcal B}}(\{u,u'\})}r).
\end{equation*}
As $|N_{H_{\mathcal B}}(\{u,u'\})|\ge s_*^2n/2\ge\beta_{\rm abs}n$ and
$6C_{\rm fac}d/n+\varepsilon_*/8\le\eta_{\rm abs}$ for sufficiently large $n$, these
estimates verify~\ref{item:ordinary-relative-absorber:common} with
$\beta_{\rm abs}$, $a_{\rm fac}$ and $B_{\rm fac}$ playing the roles of $\beta$, $a_*$ and
$B_\omega$, for every pair of distinct hubs.

\paragraph{Reservation of the terminal absorbers.}
By \eqref{eq:completion:ordinary-order-hierarchy}, $M_*\ge K_*N_*$.
We construct the absorbers in a fixed order $\prec$ on $\mathcal L$. When constructing
$A_L$, we exclude the vertices $I_0:=\bigcup_{L'\prec L}N_{L'}$, where
$N_{L'}:=V(A_{L'})\setminus V(L')$, and let $F_0:=\varnothing$. Then
$|I_0|\le K_*M_{\rm one}\le M_*$, by the bound on $|N_{L'}|$ below.
Theorem~\ref{thm:new:ordinary-relative-absorber}, with the parameters used for $M_{\rm one}$
and with $V_1$, $U_1$ and $M_*$ playing the roles of $I_V$, $I_U$ and $f$, gives
absorbers $A_L\subseteq\mathcal B$ for all $L\in\mathcal L$.
Its conditions on $I_V,I_U$ hold since
$|V_1|,|U_1|\le\epsilon n\le\epsilon_{\rm abs}n$, as $\epsilon\le\varepsilon_*\le\epsilon_{\rm abs}$.
Each application gives
\begin{equation*}
 |N_L|\le M_{\rm one},\quad
 N_L\cap(V_1\cup U_1\cup I_0)=\varnothing,\quad
 E(A_L)\cap E(L)=\varnothing,\quad
 E(A_L[V(L)])=\varnothing,
\end{equation*}
and $A_L$ and $A_L\cup L$ have ordinary $r$-wheel decompositions.
Let $\mathcal A:=\bigcup_{L\in\mathcal L}A_L$.
Every edge of $A_L$ has an endpoint in $N_L$, as $E(A_L[V(L)])=\varnothing$. The sets
$N_L$ are pairwise disjoint and disjoint from $V_1\cup U_1$, which contains $V(L')$ for
every $L'\in\mathcal L$. So the absorbers are pairwise edge-disjoint,
$\mathcal A[V_1\cup U_1]=\varnothing$, and $E(\mathcal A)\cap E(L)=\varnothing$ for every
$L\in\mathcal L$. Moreover, $|V(A_L)|\le|V(L)|+|N_L|<2m_*+M_{\rm one}=N_*$, so
$\sum_{L\in\mathcal L}|V(A_L)|\le K_*N_*\le M_*$.
For each $L\in\mathcal L$, an
$r$-wheel decomposition of $\mathcal A\cup L$ is obtained by
combining the decomposition of $A_L\cup L$ with those of
$A_{L'}$ for $L'\in\mathcal L\setminus\{L\}$.
As $|V(\mathcal A)|\le\sum_{L\in\mathcal L}|V(A_L)|\le M_*=M_{\rm abs}$,
$\mathcal A[I\cup J]=\mathcal A[V_1\cup U_1]=\varnothing$ and
$\Pr(\mathcal E_{\rm amb})\ge1-n^{-12}$, this proves the lemma.
\end{proof}

\subsection{Marked completion}
\label{subsec:completion:marked-proofs}
This subsection proves
Lemmas~\ref{lem:completion:marked-near:balance}--\ref{lem:completion:marked-near:packing},
which completes the proof of the marked cover-down step, and then
Lemmas~\ref{lem:completion:marked-vortex} and~\ref{lem:completion:marked-absorbers}.
The proofs follow those of Section~\ref{subsec:completion:ordinary-proofs}
in the same order. Here the cycle weightings come from
Theorem~\ref{thm:four:successor-kernel}, the estimates for the random completion subgraph from
Lemmas~\ref{lem:pr:marked-realisation}
and~\ref{lem:completion:marked-reference}--\ref{lem:completion:marked-reference-loads}
and from McDiarmid's bounded-differences inequality
(Theorem~\ref{thm:prelim:bounded-differences}), and the absorbers
from Theorem~\ref{thm:new:marked-relative-absorber}. The sampled rim states already
determine the direction of each rim arc, so no orientation is chosen. For
hypothesis~\ref{item:marked-relative-absorber:common} of
Theorem~\ref{thm:new:marked-relative-absorber}, the proof of
Lemma~\ref{lem:completion:marked-absorbers} also fixes, before sampling, a
common weighting $\phi$ on the family $\mathcal C^K_{c,3d}(P;V)$ of
\eqref{eq:completion:parent-marked-cycles} with $A=V$, and for each pair of distinct hubs
it thins their common type-$0$ spoke neighborhood with independent Bernoulli variables of
mean $1/(c-1)$, drawn independently of the random completion subgraph.

\paragraph{Constants.}
Let $0<\alpha_0<1/2$, $\varrho_*$ and $s_*$ be as in Setting~\ref{set:completion:marked-step}.
Recall from Section~\ref{subsec:completion:marked-plan} that $\alpha=\alpha_0/40$,
$p_{\rm rim}=\varrho_*s_*/2$ and
$c_0=\max\{8,c_{\rm succ}(\alpha/4),\lceil c_{\rm cap}\rceil\}$. This is also the integer
$c_0$ of Lemmas~\ref{lem:completion:marked-vortex}
and~\ref{lem:completion:marked-absorbers}. Let $c\ge c_0$, and set
$\kappa:=\varrho_*/8$, $t_*:=s_*/(c-1)$,
$p_{\min}:=p_{\rm rim}/(c-1)$, $p_{\rm abs}:=p_{\min}/2$,
$q_{\min}:=t_*^2$ and $a_{\min}:=(c-1)q_{\min}$.
Let $B_{\rm succ}$ be the constant of Theorem~\ref{thm:four:successor-kernel} with
$\alpha/4$ playing the role of $\beta$.
Let $\beta_{\rm pack}$ be the constant $\beta$ of
Lemma~\ref{lem:completion:marked-reference-configurations} with $4\alpha$ playing the role of
$\alpha$. Set $\delta_D:=\min\{4\alpha,p_{\min},t_*\}/256$ and
$h_D:=\min\{4\alpha p_{\min},t_*\}/128$, the constants $\delta_D$ and $h_D$ of
Lemma~\ref{lem:completion:marked-reference} with $4\alpha$ playing the role of $\gamma$. Set
\begin{equation*}
\begin{gathered}
 B_\omega:=2B_{\rm succ}p_{\min}^{1-2c},\qquad
 B_{\rm com}:=2B_{\rm succ}a_{\min}^{1-c}p_{\min}^{-c},\\
 \nu_{\rm abs}:=\tfrac14\min\{\alpha p_{\rm abs}^4,\kappa p_{\rm abs}^{c+6}\},\qquad
  \beta_{\rm com}:=8\beta_{\rm pack}(c-1)^{1-c},
\end{gathered}
\end{equation*}
and let $\eta_{\rm com}$ and $\epsilon_{\rm abs}$ be the constants $\eta_0$ and
$\epsilon_{\rm abs}$ given by Theorem~\ref{thm:new:marked-relative-absorber} when $\nu_{\rm abs}$,
$p_{\rm abs}$, $\beta_{\rm com}$ and $B_{\rm com}$ play the roles of $\nu$, $p_*$,
$\beta$ and $B_\omega$. Set
\begin{equation*}
  \omega_{\rm est}:=\min\{\kappa,1/B_\omega,\delta_D,2h_D,\beta_{\rm pack}\},\qquad
 C_{\rm ch}:=C_{\rm ch}(c,\kappa,B_\omega),\qquad
 C_{\rm inc}:=2C_{\rm ch},
\end{equation*}
with $C_{\rm ch}(c,\kappa,B_\omega)$ from \eqref{eq:completion:marked-change-constant}.
All these constants depend only on $c,\alpha_0,\varrho_*$ and $s_*$.
Here $\alpha<1/20$ and $p_{\rm rim}<1/2$. As $\omega_{\rm est}\le\kappa=\varrho_*/8$ and
$\omega_{\rm est}\le\delta_D<t_*=s_*/(c-1)$, the bound on $\omega_{\rm est}$ in
Section~\ref{subsec:completion:marked-plan} holds.

\begin{proof}[Proof of Lemmas~\ref{lem:completion:marked-near:balance}--\ref{lem:completion:marked-near:packing}]
We work in Setting~\ref{set:completion:marked-step} with $c\ge c_0$. We may assume that the constants of
\eqref{eq:completion:marked-near-hierarchy} satisfy, with a new constant
$\delta_{\rm sam}$,
\begin{equation}
 0<\delta\ll\delta_{\rm sam}
 \ll\delta_{\rm bal}\ll\sigma\ll\eta_{\rm bal}\ll\gamma
 \ll\epsilon\ll\varepsilon_*
 \ll1/C_{\rm inc},\omega_{\rm est},\alpha_0,\varrho_*,s_*,1/c,
 \label{eq:completion:marked-proof-hierarchy}
\end{equation}
and we set $\delta_P:=32\delta$. As $1/N\ll1/d,\delta$, we
may also assume that $6d\le\delta_{\rm sam}m/32$ and that every integer
$a\ge\kappa\epsilon N/8$ satisfies $\kappa a\ge2$ and exceeds the
thresholds of Theorem~\ref{thm:four:successor-kernel} and
Lemmas~\ref{lem:completion:marked-reference},
\ref{lem:completion:marked-reference-configurations}
and~\ref{lem:completion:marked-reference-loads} for the parameters used below.
Let $p$ and $p_K$ be as in \eqref{eq:family:marked-probabilities}. Then $p\ge p_{\rm rim}$
and $p,p_K,s,t\ge p_{\min}$.

\paragraph{The domains.}
The estimates concern the two local tuples of
\eqref{eq:completion:marked-local-domains} and the packing pair $(V',U')$. Let
$(A,B)$ be one of $(V,U)$, $(V',U')$ and $(I',J')$, and set $a:=|A|$ and
$D_A:=2|B|/\varrho$. Then every $v\in V$ satisfies
\begin{equation}
 d_P(v;A)=D_A\pm\delta_Pa/8,\qquad
 d_P(v;A)>(1/2+10\alpha)a,\qquad
 \frac a2\le D_A\le2a,\qquad \kappa a\le|B|\le a,
 \label{eq:completion:marked-domain-bounds}
\end{equation}
and $N\le3a/\epsilon$. For $(V,U)$ the first two bounds are in
\eqref{eq:family:protected-profiles:marked}. For the other two pairs,
\eqref{eq:protected:geometry:marked} gives $|V'|\ge N-2\epsilon m\ge N/2$ and
$|I'|\ge(1-2\epsilon)m\ge m/2$, and, as $T\subseteq I\subseteq V$,
\eqref{eq:family:protected-profiles:marked} gives
\begin{equation*}
 d_P(v;V')=d_P(v)-d_P(v;T)=2|U'|/\varrho\pm2\delta N,\qquad
 d_P(v;I')=d_P(v;I)-d_P(v;T)=2|J'|/\varrho\pm2\delta m.
\end{equation*}
So the error is at most $4\delta a=\delta_Pa/8$ in both cases. Also,
$d_P(v;V')\ge d_P(v)-|T|\ge(1/2+\alpha_0/2-2\epsilon)N$ and
$d_P(v;I')\ge d_P(v;I)-|T|\ge(1/2+\alpha_0/2-2\epsilon)m$, which exceed
$(1/2+10\alpha)a$ as $10\alpha=\alpha_0/4$. In all three cases, the first two
bounds and $d_P(v;A)\le a$ give $a/2\le D_A\le2a$, and
$|B|=\varrho D_A/2$ then gives $\kappa a\le\varrho_*a/4\le|B|\le a$. The bound on $N$
holds as $N\le2m/\epsilon$ and $a\ge|I'|\ge(1-2\epsilon)m$.

Since $\pi(I)=I$ and $\pi(T)=T$, the sets $V'$ and $I'$ are $\pi$-invariant.
Each local or packing rim-vertex set $A$ is therefore a union of cycles of $\pi$.
In particular, a type-$K$ arc $x\to y$ with $x,y\in A$ has physical image
$\{x,\pi(y)\}\subseteq A$.

\paragraph{The fixed coefficient functions.}
For each local tuple and for the packing pair, with rim-vertex set $A$ and hub set
$B$, recall that $D_A=2|B|/\varrho$. By \eqref{eq:completion:marked-domain-bounds}, $|A|/2\le D_A\le2|A|$, and every $v\in A$
satisfies $d_P(v;A)=D_A\pm\delta_P|A|/8$ and $d_P(v;A)>(1/2+10\alpha)|A|$.
We apply Theorem~\ref{thm:four:successor-kernel} with $P[A]$, $\pi|_A$, $D_A$,
$\alpha/4$, $3d$ and $\varepsilon_*/16$ playing the roles of $G$, $\pi$, $D$, $\beta$,
$b$ and $\tau$.
A tuple $(x_0,\ldots,x_{c-1})$ from the theorem gives a cycle in
$\mathcal C^K_{c,3d}(P;A)$. Indeed, the cycle-length bound on $\pi$ and
$(3d,\pi)$-separation imply that $\pi(x_0)$ differs from every entry,
so the shifted closing edge is distinct from the other physical rim edges.
Conversely, following the arcs of any $C\in\mathcal C^K_{c,3d}(P;A)$ from its marked head gives
such a tuple. As $A$ is a union of cycles of $\pi$, the distances under $\pi|_A$ and
$\pi$ agree on $A$. Thus the positional arc and vertex estimates assumed in
Lemma~\ref{lem:completion:marked-reference-loads}, with $\varepsilon_*/16$ playing the role
of $\tau$, hold for the induced cycle weighting, which we
denote by $\lambda_A$ on a local tuple and by $\lambda^{\rm pack}$ on
the packing pair. In both cases the cycle weights lie between
$B_{\rm succ}^{-1}|A|^{2-c}$ and $B_{\rm succ}|A|^{2-c}$.

On a local tuple, substituting $\lambda_A$ in \eqref{eq:family:marked-seed}
gives the same weighting for every $u\in Y$, which we denote by $\omega_A$.
On the packing pair the same formula with $\lambda^{\rm pack}$ gives $w_0(W(C,u))$
for $u\in B$, independently of the hub for each fixed $C$.
Since $|A|/2\le D_A\le2|A|$ and $p,p_K,s\ge p_{\min}$, the weights $\omega_A(C)$ and
$w_0(W(C,u))$ lie between $B_{\omega}^{-1}|A|^{1-c}$ and $B_{\omega}|A|^{1-c}$.
As $\omega_{\rm est}\le1/B_\omega$, this gives the weight bounds in
Lemma~\ref{lem:completion:marked-near:local} on the local tuples and
\eqref{eq:protected:marked-weight-data} on the packing pair, where $n'=|A|$.

The functions $\omega_A$ and $w_0$ do not depend on $\mathcal B$, and
are those of Lemmas~\ref{lem:completion:marked-near:local}
and~\ref{lem:completion:marked-near:packing}.

\paragraph{Estimates for the random completion subgraph.}
Let $\mathcal E^+$ be the event that $\mathcal B$ has the following four properties,
with the coefficient functions fixed above.
\begin{enumerate}[label=\textup{(\alph*)}]
\item\label{item:completion:marked-sample:balance}
$\max\{\|\mathbf a_{\mathcal B}^{I,J}\|_{V,U},\|\mathbf a_{\mathcal B}^{T,W}\|_{V,U}\}
\le\delta_{\rm sam}m/8$.
\item\label{item:completion:marked-sample:local}
On both local tuples,
\eqref{eq:completion:marked-spoke-intersections}--\eqref{eq:completion:marked-hub-intersections}
and the loads in \eqref{eq:protected:marked-local-loads} hold for $\mathcal B$ with
$\varepsilon_*/8$ in place of $\varepsilon_*$, and
\eqref{eq:protected:marked-one-hub-cycle-count} and
\eqref{eq:protected:marked-one-hub-path-count} hold with $2\omega_{\rm est}$ in place of
$\omega_{\rm est}$.
\item\label{item:completion:marked-sample:packing}
In $\mathcal B[V'\cup U']$, the rim degrees in \eqref{eq:protected:marked-rim-data} and
the loads $\widehat L_e$ satisfy their estimates with $\varepsilon_*/8$ in place of
$\varepsilon_*$, and the lower bounds in \eqref{eq:protected:marked-rim-data} and
\eqref{eq:protected:marked-extension-data} hold with $16\alpha_cp^2$ and
$16\omega_{\rm est}$ in place of $8\alpha_cp^2$ and $8\omega_{\rm est}$.
\item\label{item:completion:marked-sample:cuts}
The graphs in \eqref{eq:protected:marked-cut-data}, taken for $\mathcal B$,
satisfy the large-cut conditions with parameters $(\omega_{\rm est},8\omega_{\rm est})$
on $(V',U')$ and on $(I,J)$, and $(\delta_{\rm cut},16h_{\rm cut})$ for $R^0$ on $(V',U')$.
\end{enumerate}
We show that $\Pr((\mathcal E^+)^c)\le N^{-1/2}/4$, bounding this probability domain
by domain.
Lemma~\ref{lem:pr:marked-realisation} gives the neighborhood and degree counts,
Lemma~\ref{lem:completion:marked-reference-loads} the loads,
Lemma~\ref{lem:completion:marked-reference} the packing degrees, the two-step counts and
the cuts, and Lemma~\ref{lem:completion:marked-reference-configurations} the one-hub cycle
and path counts and the remaining packing counts.

Fix one of the two local tuples $(A,B;X,Y)$, and set $a:=|A|$, $b:=|B|$ and
$D_A:=2b/\varrho$. By \eqref{eq:completion:marked-domain-bounds},
$\kappa a\le b\le a$, $a/2\le D_A\le2a$ and $d_P(x;A)>(1/2+10\alpha)a$ for $x\in X$, and
$|X|,|Y|\le N\le3a/\epsilon$. The set $A$ is $\pi$-invariant.

\paragraph{Marked neighborhood estimates, cycle counts and loads.}
For the fixed tuple $(A,B;X,Y)$ we use the weighting $\lambda_A$ fixed above
and, for each $u\in Y$, the coefficients
$\omega_{A,u}=\omega_A$ obtained from it in \eqref{eq:family:marked-seed}.

We apply Lemma~\ref{lem:pr:marked-realisation} with $3$ and $\varepsilon_*/8$ playing the
roles of $h$ and $\varepsilon$. We count vertices in $A$ for rim roots in $X$ and hub roots in $Y$,
and we count hubs in $B$ for rim roots in $X$.
For \eqref{eq:completion:marked-row-patterns}, take in \eqref{eq:cn:marked-row-count} the
rim roots displayed there, and put each displayed hub into the hub set of its spoke type.
By the root restrictions in the last two lines of
\eqref{eq:completion:marked-row-patterns}, the two rim arcs at any vertex of the
intersection on the right-hand side have distinct physical edges.
For~\eqref{eq:completion:marked-spoke-intersections}, take all the sets $S_\tau^\xi$
empty, and put the at most three prescribed hubs into the hub set of
type~$j$. For \eqref{eq:completion:marked-hub-intersections}, use
\eqref{eq:cn:marked-index-count} with the displayed separated sets $S_0,S_K$.
This gives these neighborhood bounds with errors $(\varepsilon_*/8)a$ and
$(\varepsilon_*/8)|B|$, simultaneously for all the stated roots.
As $|X|,|Y|\le3a/\epsilon$, there are at most $16(4a/\epsilon)^3$ instances, and each
counts in a set of size at least $\kappa a$. Hence the probability that any of these
neighborhood estimates fails is at most
$32(4a/\epsilon)^3\exp(-c_{3,d}\varepsilon_*^2\kappa a/64)$, with $c_{3,d}$ from
Lemma~\ref{lem:pr:marked-realisation}.

For each $u\in Y$ we need lower bounds on $|\mathcal C^A(u)|$ and
$|\mathcal F_j^A(v,v';u)|$, including when $u\in Y\setminus B$. We deduce them from the
two-hub counts of Lemma~\ref{lem:completion:marked-reference-configurations}.
Before sampling, fix for each $u\in Y$ a set $Y_u\subseteq Y$ of size $b$ containing $u$
and a hub $u'\in Y_u\setminus\{u\}$. This is possible as $B\subseteq Y$ and
$b\ge\kappa a\ge2$. As $\pi(A)=A$, the restriction $\mathcal B[A\cup Y_u]$ is the
marked random completion subgraph on $(P[A],A,Y_u,\pi|_A)$ with the restricted arrays, as noted
at the beginning of this section. Here
$\delta(P[A])>(1/2+10\alpha)a$ and $\kappa a\le|Y_u|\le a$, so we may apply
Lemma~\ref{lem:completion:marked-reference-configurations} to this random completion subgraph with $4\alpha$
playing the role of $\alpha$. With probability at least $1-a^{-20}$, its families in
$\mathcal B[A\cup Y_u]$ satisfy
$|\mathcal C(u,u')|\ge16\beta_{\rm pack}a^c$ and
$|\mathcal F_j(v,v';u,u')|\ge16\beta_{\rm pack}a^{c-1}$ for all distinct $v,v'\in A$ and
$j\in\{0,K\}$. The one-hub families are defined by the same conditions without those on
the spokes at $u'$, and the distances under $\pi|_A$ and $\pi$ agree on $A$. So every cycle
of $\mathcal C(u,u')$ belongs to $\mathcal C^A(u)$, and every tuple of
$\mathcal F_j(v,v';u,u')$ belongs to $\mathcal F_j^A(v,v';u)$. As
$\omega_{\rm est}\le\beta_{\rm pack}$, the one-hub counts of $\mathcal B$ at $u$ are at
least $2\omega_{\rm est}a^c$ and $2\omega_{\rm est}a^{c-1}$. Summing over $u\in Y$, with
$|Y|\le3a/\epsilon$, we find that the one-hub counts fail with
probability at most $3a^{-19}/\epsilon$.

For the fixed tuple, we apply Lemma~\ref{lem:completion:marked-reference-loads} with
$B_{\rm succ}$, $3/\epsilon$, $\varepsilon_*/16$ and $\varepsilon_*/16$ playing the roles
of $B_\lambda$, $K_{\rm out}$, $\tau$ and $\eta$, and with the weighting $\lambda_A$
fixed above. Its hypotheses hold: $\pi(A)=A$,
$|Y|\le3a/\epsilon$ and $a/2\le D_A\le2a$, and
$\lambda_A$ has the positional and weight bounds stated above. With $\omega_{A,u}=\omega_A$, the lemma gives
$\widehat Z^A_{v,u,j}=1\pm \varepsilon_*/8$ for all $v\in A$, $u\in Y$ and
$j\in\{0,K\}$, with probability at least $1-a^{-20}$.
Together with the neighborhood estimates and one-hub counts,
these bounds give \ref{item:completion:marked-sample:local} on
$(A,B;X,Y)$.
For this fixed tuple, the probability that they fail is at most
$a^{-18}$, as $N\le3a/\epsilon$ and $N$ is large.

\paragraph{Marked estimates for approximate packing and large-cut bounds on $(I,J)$.}
Let $(A,B):=(V',U')$, $a:=|A|=n'$ and $D_A:=2|B|/\varrho=D'$.
As $\pi(A)=A$, the restriction $\mathcal B[A\cup B]$ is the marked random completion subgraph on
$(P[A],A,B,\pi|_A)$ with parameters $c,\varrho,s,d,(a_u)_{u\in B},(b_u)_{u\in B}$.
By \eqref{eq:completion:marked-domain-bounds}, $\kappa a\le|B|\le a$, and
every $x\in A$ satisfies $d_P(x;A)=D_A\pm\delta_Pa/8$ and $d_P(x;A)>(1/2+10\alpha)a$.
We apply Lemma~\ref{lem:completion:marked-reference} to this random completion subgraph, with $4\alpha$,
$\varepsilon_*/8$ and $\delta_P/8$ playing the roles of $\gamma$,
$\varepsilon$ and $\delta_P$. It gives the degree bounds
in~\eqref{eq:protected:marked-rim-data} with error $\varepsilon_*a/8$, and
\begin{equation*}
 |N_{R^0}^+(x;A)\cap N_{R^0}^-(y;A)|\ge6\alpha p^2a
       \ge16\alpha_cp^2a\qquad(x\ne y\in A),
\end{equation*}
with $\alpha_c=\alpha/4$.
Decreasing either parameter in \eqref{eq:cuts:large} weakens the large-cut condition.
For the type-$0$ rim graph, the lemma gives this condition with parameters
$(\min\{\alpha/16,p/128\},\alpha p)$. As
$\delta_{\rm cut}=\min\{\alpha/64,p/128\}$ and $16h_{\rm cut}=\alpha p/4$, this gives the
$(\delta_{\rm cut},16h_{\rm cut})$ condition.
As $\omega_{\rm est}\le\min\{\delta_D,2h_D\}$, the $(\delta_D,16h_D)$ conditions of the
lemma for the bipartite representations of $R^0_{\mathcal B}[A]$ and $R^K_{\mathcal B}[A]$
and for the spoke graphs $H^0_{\mathcal B}[A,B]$ and $H^K_{\mathcal B}[A,B]$ give the
$(\omega_{\rm est},8\omega_{\rm est})$ conditions on the
packing pair.

As $\pi(I)=I$, likewise $\mathcal B[I\cup J]$ is the marked random completion subgraph on
$(P[I],I,J,\pi|_I)$ with the restricted arrays.
By \eqref{eq:protected:geometry:marked} and
\eqref{eq:family:protected-profiles:marked},
$\kappa m\le|J|\le m$, and every $v\in I$ satisfies
$d_P(v;I)=2|J|/\varrho\pm\delta_Pm/8$ and
$d_P(v;I)>(1/2+10\alpha)m$.
Lemma~\ref{lem:completion:marked-reference}, applied in the same way to this random completion subgraph, gives
the $(\delta_D,16h_D)$ conditions on $(I,J)$, and hence the
$(\omega_{\rm est},8\omega_{\rm est})$ conditions on this
pair. This is \ref{item:completion:marked-sample:cuts}.

We apply Lemma~\ref{lem:completion:marked-reference-configurations} to
$\mathcal B[A\cup B]$ on $(P[A],A,B,\pi|_A)$, with $4\alpha$ playing the role of $\alpha$.
As $\omega_{\rm est}\le\beta_{\rm pack}$, it gives
\eqref{eq:protected:marked-extension-data} for $\mathcal B$ with $16\omega_{\rm est}$ in
place of $8\omega_{\rm est}$.

Finally, we apply Lemma~\ref{lem:completion:marked-reference-loads} with $B$, $1$,
$B_{\rm succ}$, $\varepsilon_*/16$ and $\varepsilon_*/16$ playing the roles of $Y$,
$K_{\rm out}$, $B_\lambda$, $\tau$ and $\eta$, and with the cycle weighting
$\lambda^{\rm pack}$. Its hypotheses hold as for the local tuples, with $|B|\le a$.
The corresponding wheel weighting is $w_0$, and the lemma gives
$\widehat L_e=1\pm \varepsilon_*/8$ for every $e\in\mathfrak E^{\rm mark}(A,B)$.
Together with the degree bounds and the lower bounds above, this is
\ref{item:completion:marked-sample:packing}.
On the packing pair, the estimates of Lemmas~\ref{lem:completion:marked-reference},
\ref{lem:completion:marked-reference-configurations}
and~\ref{lem:completion:marked-reference-loads} fail with probability at most
$3a^{-20}$, and on $(I,J)$ the cut estimates fail with
probability at most $m^{-20}$.

\paragraph{Balances and the total failure probability.}
Write $R:=R^0_{\mathcal B}\mathbin{\dot\cup} R^K_{\mathcal B}$ and
$H:=H^0_{\mathcal B}\mathbin{\dot\cup} H^K_{\mathcal B}$ for the rim and spoke graphs of
$\mathcal B$. Let $(A,B)$ be $(I,J)$ or $(T,W)$. For roots $v\in V$ and $u\in U$, the
expected degrees in $\mathcal B$ are
\begin{equation*}
\begin{aligned}
 \mathbb E d_R^+(v;A)&=(p+p_K)d_P(v;A)+O_d(1),\qquad
 \mathbb E d_R^-(v;A)=p\,d_P(v;A)+p_K\,d_P(\pi(v);A)+O_d(1),\\
 \mathbb E d_{R^K}^-(v;A)&=p_K\,d_P(\pi(v);A)+O_d(1),\\
 \mathbb E d_H(v;B)&=(s+t)|B|,\qquad
 \mathbb E d_{H^K}(v;B)=t|B|,\qquad
 \mathbb E d_{H^0}(u;A)=s|A|,\qquad
 \mathbb E d_{H^K}(u;A)=t|A|.
\end{aligned}
\end{equation*}
For each arc type, the $\pi$-ball of radius $3d$ has at most $6d+1$ vertices,
one of which makes the two endpoints of the represented edge coincide.
Since $P$ is simple, the distance restriction therefore excludes at most $6d$
possible neighbors. Restriction to the $\pi$-invariant set $A$ cannot
increase this loss. Hence the errors in the two total rim-degree means are
at most $6d(p+p_K)$, and that in the incoming type-$K$ mean is at most $6dp_K$.
Combining $(p+p_K)\cdot2|B|/\varrho=(s+t)|B|$, $p_K\cdot2|B|/\varrho=t|B|$ and $s=(c-1)t$
with \eqref{eq:family:protected-profiles:marked} gives
\begin{equation*}
 \max\left\{
 \left|\mathbb E(d_R^\pm(v;A)-d_H(v;B))\right|,
 \left|\mathbb E(d_{R^K}^-(v;A)-d_{H^K}(v;B))\right|
 \right\}\le\delta m+6d\le\delta_{\rm sam}m/16,
\end{equation*}
whereas
$\mathbb E(d_{H^0}(u;A)-(c-1)d_{H^K}(u;A))=0$.
Here $\delta\le\delta_{\rm sam}/32$ and $6d\le\delta_{\rm sam}m/32$.
The incoming means use the estimate for $d_P(\pi(v);A)$, and $\pi(v)\in V$.

A type-specific degree into a set of at most $\delta_{\rm sam}m/(32c)$ elements differs
from its expectation by at most $\delta_{\rm sam}m/(32c)$. For the other sets among $I$,
$J$, $T$ and $W$, each of the degrees listed next is a singleton count in
\eqref{eq:cn:marked-row-count} or~\eqref{eq:cn:marked-index-count}, and we apply
Lemma~\ref{lem:pr:marked-realisation} with $1$ and $\delta_{\rm sam}/(32c)$ playing the
roles of $h$ and $\varepsilon$ to the degrees $d_{R^0}^{\pm}(v;A)$, $d_{R^K}^{\pm}(v;A)$,
$d_{H^0}(v;B)$, $d_{H^K}(v;B)$, $d_{H^0}(u;A)$ and $d_{H^K}(u;A)$ for all roots
$v\in V$ and $u\in U$, including roots outside $A$ and $B$, respectively.
Since $|A|,|B|\le m$, in all cases each of these degrees deviates from its
mean by at most $\delta_{\rm sam}m/(32c)$, with total failure probability at most
$32N\exp(-c_{1,d}\delta_{\rm sam}^3m/(32c)^3)$,
where $c_{1,d}>0$ is the constant of Lemma~\ref{lem:pr:marked-realisation} with $1$ playing the role of $h$.
In the balance differences $a^{+,A,B}$, $a^{-,A,B}$, $a^{K,A,B}$
and $a^{{\rm hub},A}$, the sums of the absolute coefficients of the
type-specific degrees are $4,4,2$ and $c$, respectively.
Since $c\ge8$, each difference deviates from its mean by at most
$\delta_{\rm sam}m/32$ whenever the degree bounds hold.
Adding the mean error gives at most $3\delta_{\rm sam}m/32<\delta_{\rm sam}m/8$.
This is \ref{item:completion:marked-sample:balance}.

The rim-vertex sets of the two local tuples and of the packing pair have at least
$\epsilon N/4$ elements, and $m\ge\epsilon N/2$.
So the preceding bounds, including the union over all roots in the lists above, give
$\Pr((\mathcal E^+)^c)\le C_{\rm fail}N^{-1}$, where $C_{\rm fail}$ depends only on
$c,d,\epsilon,\alpha_0,\varrho_*,s_*,\varepsilon_*,\delta_{\rm sam}$ and $\delta$. As $1/N\ll1/d,\delta$, we have $C_{\rm fail}N^{-1}\le N^{-1/2}/4$.

\paragraph{From the random completion subgraph to the completion hosts.}
Fix an outcome in $\mathcal E^+$, and let $\mathcal R$ be as in
Lemma~\ref{lem:completion:marked-near:balance}. By
\eqref{eq:completion:marked-domain-bounds} and the bounds on the coefficient
functions, the two local tuples and the packing pair satisfy the assumptions of
Section~\ref{subsec:completion:marked-comparisons} with $\kappa$ and $B_\omega$: each
has $\pi(A)=A$ and $\kappa|A|\le|B|\le|A|$, and $\omega_A$ and
$w_0$ are at most $B_\omega|A|^{1-c}$. Since $\Delta_*$ bounds the changed typed rim
arcs and spokes at their auxiliary and at their physical endpoints,
\eqref{eq:completion:marked-comparison-summary} applies with $\mathcal B$ and
$\mathcal R$ playing the roles of $\mathcal Q$ and $\widetilde{\mathcal Q}$, with
$\gamma N$ playing the role of $u_{\rm ch}$ and with the constant $C_{\rm ch}$. Both graphs
use the functions $\omega_A$ and the weighting $w_0$ fixed above, and each sum is
compared at all its roots, also when a root arc or spoke is absent. As
$C_{\rm ch}=C_{\rm inc}/2$, $n'=|V'|\ge N/2$ and $|I'|\ge\epsilon N/4$, the bounds in
\eqref{eq:completion:marked-comparison-summary} on
$(V,U;V,U)$ and on $(V',U')$, including the loss in the large-cut
coefficients on $(V',U')$, are at most $C_{\rm inc}\gamma$, and those on
$(I',J';V',U')$ are at most
$C_{\rm ch}\gamma N/|I'|\le2C_{\rm inc}\gamma/\epsilon$. By
\eqref{eq:completion:marked-hub-change}, each $|\widehat U_C|$ changes by at most
$c\gamma N\le C_{\rm inc}\gamma n'$, as $C_{\rm ch}\ge c$ by
\eqref{eq:completion:marked-change-constant}, and each two-step type-$0$ count in
\eqref{eq:protected:marked-rim-data} by at most $2\gamma N\le C_{\rm inc}\gamma n'$.

For the restricted balances, let $v\in V$ and $u\in U$, and consider the
restrictions to $(I,J)$ and to $(T,W)$. Every typed rim arc or
spoke counted in these differences at $v$ or $u$ has an auxiliary endpoint in
$I\cup J$. So by \eqref{eq:completion:marked-step:close} each of the type-specific
degrees $d^\pm_{R^j}(v;\cdot)$,
$d_{H^j}(v;\cdot)$ and $d_{H^j}(u;\cdot)$, $j\in\{0,K\}$, that make up the differences in
\eqref{eq:completion:marked-differences} changes by at most $\sigma N$. Written in these
degrees, the four differences have absolute coefficient sums $4$, $4$, $2$ and $c$, the
last because the type-$K$ hub degree has the coefficient $c-1$. So each difference
changes by at most $c\sigma N\le(2c\sigma/\epsilon)m$, and the differences are at
most $(\delta_{\rm sam}/8+2c\sigma/\epsilon)m\le\eta_{\rm bal}m$ in absolute
value. For roots $v\in I$ and $u\in J$, all these rim arcs and spokes lie in
$I\cup J$, where $\mathcal R$ and $\mathcal B$ agree, so the bound
$\delta_{\rm sam}m/8\le\delta_{\rm bal}m$ remains. This is
\eqref{eq:protected:marked-reference-errors}.
On both local tuples, the errors of the normalized neighborhood counts and of the
loads are at most
$\varepsilon_*/8+2C_{\rm inc}\gamma/\epsilon\le\varepsilon_*$, and the
targets in
\eqref{eq:completion:marked-spoke-intersections}--\eqref{eq:completion:marked-hub-intersections}
are unchanged. For $(A,Y)=(V,U),(I',U')$, every $u\in Y$, distinct $v,v'\in A$
and $j\in\{0,K\}$, the counts in \eqref{eq:protected:marked-one-hub-cycle-count} and
\eqref{eq:protected:marked-one-hub-path-count} satisfy
$|\mathcal C^A(u;\mathcal R)|\ge(2\omega_{\rm est}-2C_{\rm inc}\gamma/\epsilon)|A|^c
\ge\omega_{\rm est}|A|^c$, and likewise
$|\mathcal F_j^A(v,v';u;\mathcal R)|\ge\omega_{\rm est}|A|^{c-1}$.
This gives the properties in Lemmas~\ref{lem:completion:marked-near:nbhd} and~\ref{lem:completion:marked-near:local}.
With $D'=2|U'|/\varrho$, every $v\in V'$
satisfies $d^\pm_{R^0_{\mathcal R}}(v;V')=pD'\pm(\varepsilon_*/8+C_{\rm inc}\gamma)n'$
and $d^\pm_{R^K_{\mathcal R}}(v;V')=pD'/(c-1)\pm(\varepsilon_*/8+C_{\rm inc}\gamma)n'$, and
$\widehat L_e=1\pm(\varepsilon_*/8+C_{\rm inc}\gamma)$ for every
$e\in\mathfrak E^{\rm mark}(V',U')$, where
$\varepsilon_*/8+C_{\rm inc}\gamma\le\varepsilon_*$. The quantities $|\widehat U_C|/n'$,
$|\mathcal C(u,u')|/(n')^c$ and $|\mathcal F_j(v,v';u,u')|/(n')^{c-1}$ are at least
$16\omega_{\rm est}-C_{\rm inc}\gamma\ge8\omega_{\rm est}$, and the two-step type-$0$
counts divided by $n'$ are at least $16\alpha_cp^2-C_{\rm inc}\gamma\ge8\alpha_cp^2$.
This gives \eqref{eq:protected:marked-full-data}.
On $(V',U')$ the graphs $R^0,R^K,H^0,H^K$ of
$\mathcal R$ in \eqref{eq:protected:marked-cut-data} satisfy the
$(\omega_{\rm est},8\omega_{\rm est}-C_{\rm inc}\gamma)$ large-cut condition, and $R^0$
also the $(\delta_{\rm cut},16h_{\rm cut}-C_{\rm inc}\gamma)$ condition. Here
$8\omega_{\rm est}-C_{\rm inc}\gamma\ge4\omega_{\rm est}$ and
$16h_{\rm cut}-C_{\rm inc}\gamma\ge8h_{\rm cut}$. The cut graphs on $(I,J)$ depend only on
$\mathcal R[I\cup J]=\mathcal B[I\cup J]$, so they keep the coefficient
$8\omega_{\rm est}\ge2\omega_{\rm est}$. This gives
\eqref{eq:protected:marked-cut-data}.
All these inequalities hold by \eqref{eq:completion:marked-proof-hierarchy}, with
$p\ge p_{\rm rim}$ for those involving $\alpha_cp^2$ and $h_{\rm cut}$.
The loads, counts and families in \eqref{eq:protected:marked-full-data} are defined for
$\mathcal R[V'\cup U']$, as $P$ is simple, $\mathcal R$ is a marked
completion host, $\pi(V')=V'$ and the cycles of
$\mathcal C^K_{c,3d}(P;V')$ satisfy~\eqref{eq:completion:parent-marked-cycles}. The set
$\widehat U_C$ does not require the rim arcs of $C$, and
$\mathcal F_j(v,v';u,u')$ does not require the four type-$j$ root spokes
$vu,vu',v'u,v'u'$.
As $\Pr(\mathcal E^+)\ge1-N^{-1/2}/4$, this proves the four lemmas
(Lemmas~\ref{lem:completion:marked-near:balance}--\ref{lem:completion:marked-near:packing}).
\end{proof}

\begin{proof}[Proof of Lemma~\ref{lem:completion:marked-vortex}]
We work in Setting~\ref{set:completion:marked-vortex} with $c\ge c_0$. As
$D\ge(1/2+\alpha_0)n$ and $D<n$, we have $\alpha_0<1/2$.
By \eqref{eq:completion:marked-vortex-hierarchy}, we may
choose $\delta$, $\sigma$ and $\gamma$ with $\beta\le\delta$ and
$\zeta_{\rm rem}\le\sigma$ that satisfy
\eqref{eq:completion:marked-step-hierarchy}. As $1/m_*\ll1/d,\chi,\beta$, we
may assume that every integer $N\ge m_*/2$ satisfies the condition $1/N\ll1/d,\delta$ of
Setting~\ref{set:completion:marked-step}, and that $2(m_*/2)^{-1/2}\le\chi$.
Write $n_i:=|V_i|$, $u_i:=|U_i|$ and $D_i:=2u_i/\varrho$, set
$V_{\ell+1}:=U_{\ell+1}:=\varnothing$ and $n_{\ell+1}:=u_{\ell+1}:=D_{\ell+1}:=0$, and
write $\mathcal B_i:=\mathcal B[V_i\cup U_i]$ for $0\le i\le\ell+1$, so that
$\mathcal B_0=\mathcal B$ and $\mathcal B_\ell=\mathcal B[Z]$.

\paragraph{The levels of the vortex.}
Fix $0\le i<\ell$. We verify the assumptions of Setting~\ref{set:completion:marked-step} with
$(P[V_i],V_i,U_i,\pi|_{V_i})$, $(V_{i+1},U_{i+1})$, $(V_{i+2},U_{i+2})$, $n_i$ and
$\mathcal B_i$ playing the roles of $(P,V,U,\pi)$, $(I,J)$, $(T,W)$, $N$ and $\mathcal B$,
with the same $c$, $\varrho$, $s$ and $d$ and with the arrays $(a_u,b_u)_{u\in U_i}$.

Since $2u_0=\varrho D\le n$, induction gives
$2u_{i+1}=2\lfloor\epsilon u_i\rfloor\le\lfloor2\epsilon u_i\rfloor\le\lfloor\epsilon n_i\rfloor=n_{i+1}$.
As $D/n\ge1/2+\alpha_0$, \eqref{eq:family:real-centres} for $i\ge1$ and $D_0=D$ give
$u_i\ge(\varrho/2)(1/2-\beta)n_i\ge\varrho_*n_i/8$,
using $\beta<1/80$.
Since $n_{i+1}=\lfloor\epsilon n_i\rfloor\ge1$ and
$n_{i+2}+u_{i+2}\le3n_{i+2}/2$, we obtain
\begin{equation*}
  \varrho_*n_i/8\le u_i\le n_i/2,\qquad
 \epsilon n_i/2\le n_{i+1}\le\epsilon n_i,\qquad
 n_{i+2}+u_{i+2}\le2\epsilon n_{i+1}\quad(0\le i<\ell).
\end{equation*}
The first bound also holds at $i=\ell$, and the last includes the appended
empty pair. These give the size conditions
\eqref{eq:protected:geometry:marked} at level $i$.

For $j\in\{i,i+1,i+2\}\cap[1,\ell]$ and $v\in V_i$,
we have $v\in V_{\max\{0,j-2\}}$, so \eqref{eq:family:real-centres} gives
$d_P(v;V_j)=D_j\pm \beta n_j$.
The errors at level zero and at the empty level are zero.
As $\beta\le\delta$ and $n_{i+2}\le n_{i+1}$, these are the three estimates in
\eqref{eq:family:protected-profiles:marked} at level $i$. For $j\in\{i,i+1\}$
with $j\ge1$, \eqref{eq:family:real-centres} also gives
\begin{equation*}
 d_P(v;V_j)\ge(D/n-2\beta)n_j
 \ge(1/2+\alpha_0-2\beta)n_j\ge(1/2+\alpha_0/2)n_j,
\end{equation*}
and $d_P(v;V_0)=D\ge(1/2+\alpha_0)n$.
Every cycle of $\pi|_{V_i}$ is a cycle of $\pi$, so $L_{\pi|_{V_i}}\ge L_\pi>10d$, and
$\pi$ preserves $V_{i+1}$ and $V_{i+2}$. By (V1) of Definition~\ref{gls:vortex},
$\epsilon n_{\ell-1}\ge n_\ell\ge\epsilon m_*/2$, so $n_i\ge n_{\ell-1}\ge m_*/2$.
Finally, as $\pi(V_i)=V_i$, the restriction $\mathcal B_i$ is the marked random completion
subgraph on $(P[V_i],V_i,U_i,\pi|_{V_i})$ with parameters
$c,\varrho,s,d,(a_u)_{u\in U_i},(b_u)_{u\in U_i}$, as noted at the beginning of this
section.

\paragraph{The iteration.}
By the marked cover-down step (Lemma~\ref{lem:completion:marked-cover-down}), applied at every level
$0\le i<\ell$, and the union bound, its conclusion holds at all these levels with
probability at least $1-\sum_{i<\ell}n_i^{-1/2}$. Since $n_{i+1}\le\epsilon n_i$ and
$\epsilon<1/4$, this sum is at most $2n_{\ell-1}^{-1/2}\le2(m_*/2)^{-1/2}\le\chi$.
Fix such an outcome, and let $\mathcal Q$ be as in
Lemma~\ref{lem:completion:marked-vortex}. Let $\mathcal R_0:=\mathcal Q$. By
\eqref{eq:completion:marked-vortex:input},
$\Delta_*(\mathcal R_0\triangle\mathcal B_0)\le\zeta_{\rm rem}n\le\sigma n\le\gamma n$
and $\mathcal R_0[V_1\cup U_1]=\mathcal B_1$. So $\mathcal R_0$ satisfies
\eqref{eq:completion:marked-step:close} at level $0$.

Let $0\le i<\ell$, and suppose that $\mathcal R_i$ is a physically injective, marked
$c$-wheel-divisible completion host on $(P[V_i],V_i,U_i,\pi|_{V_i})$ with separation
parameter $d$ that satisfies
\eqref{eq:completion:marked-step:close} at level $i$, that is,
\begin{equation*}
 \Delta_*(\mathcal R_i\triangle\mathcal B_i)\le\gamma n_i,\qquad
 \Delta_*\bigl(\operatorname{star}(\mathcal R_i\triangle\mathcal B_i;
 V_{i+1}\cup U_{i+1})\bigr)\le\sigma n_i,\qquad
 \mathcal R_i[V_{i+1}\cup U_{i+1}]=\mathcal B_{i+1}.
\end{equation*}
Lemma~\ref{lem:completion:marked-cover-down} gives a packing $\mathcal P_i$ of
marked $c$-wheels in $\mathcal R_i$ and a marked $c$-wheel-divisible typed extended
subgraph
$\mathcal R_{i+1}\subseteq\mathcal R_i[V_{i+1}\cup U_{i+1}]=\mathcal B_{i+1}$ on
$(V_{i+1},U_{i+1},\pi|_{V_{i+1}})$, formed by the typed rim arcs and spokes of
$\mathcal R_i$ in no wheel of $\mathcal P_i$, such that
\begin{equation*}
 \Delta_*(\mathcal B_{i+1}-\mathcal R_{i+1})\le\gamma n_{i+1},\qquad
 \Delta_*\bigl(\operatorname{star}(\mathcal B_{i+1}-\mathcal R_{i+1};
 V_{i+2}\cup U_{i+2})\bigr)\le\sigma n_{i+1},\qquad
 \mathcal R_{i+1}[V_{i+2}\cup U_{i+2}]=\mathcal B_{i+2}.
\end{equation*}
Since $\mathcal R_{i+1}\subseteq\mathcal R_i$, it is physically injective.
If $i+1<\ell$, then $\mathcal R_{i+1}$ is a typed extended subgraph of
$\mathcal R_i$ on $(V_{i+1},U_{i+1})$, and $\pi(V_{i+1})=V_{i+1}$, so it is a marked
completion host on $(P[V_{i+1}],V_{i+1},U_{i+1},\pi|_{V_{i+1}})$ with separation
parameter $d$. As
$\mathcal R_{i+1}\triangle\mathcal B_{i+1}=\mathcal B_{i+1}-\mathcal R_{i+1}$, it
satisfies \eqref{eq:completion:marked-step:close} at level $i+1$.

After the last step, $L:=\mathcal R_\ell\subseteq\mathcal B_\ell=\mathcal B[Z]$ is
marked $c$-wheel-divisible, and the union of $\mathcal P_0,\ldots,\mathcal P_{\ell-1}$
decomposes $\mathcal R_0-L$ into marked $c$-wheels.
\end{proof}

\begin{proof}[Proof of Lemma~\ref{lem:completion:marked-absorbers}]
\startlocalclaims
We work in Setting~\ref{set:completion:marked-vortex} with $c\ge c_0$, and with the
constants fixed at the beginning of this subsection. As in the preceding proof,
$\alpha_0<1/2$. By
\eqref{eq:completion:marked-vortex-hierarchy} and the conditions on $n$, $M_{\rm abs}$ and
$m_*$ in Setting~\ref{set:completion:marked-vortex}, we may choose constants with
\begin{equation}
 \epsilon\ll\varepsilon_*\ll\eta_{\rm in}\ll\eta_{\rm amb}
 \ll\eta_{\rm com},\epsilon_{\rm abs},\nu_{\rm abs},q_{\min},\alpha_0,\varrho_*,s_*,1/c,
 \label{eq:completion:marked-absorber-hierarchy}
\end{equation}
and we may assume that $M_*:=M_{\rm abs}$ satisfies
\begin{equation}
 1/n\ll1/M_*\ll1/m_*\ll1/d,\varepsilon_*.
 \label{eq:completion:marked-order-hierarchy}
\end{equation}
Let $M_{\rm one}$ be the integer $M$ of Theorem~\ref{thm:new:marked-relative-absorber}
with $\nu_{\rm abs}$, $p_{\rm abs}$, $\beta_{\rm com}$, $B_{\rm com}$ and $2m_*$ playing
the roles of $\nu$, $p_*$, $\beta$, $B_\omega$ and $m_0$, and set $N_*:=M_{\rm one}+2m_*$ and $K_*:=2^{m_*^2}$.
Let $p$ and $p_K$ be as in \eqref{eq:family:marked-probabilities}. Then
$p,p_K,s,t\ge p_{\min}\ge p_{\rm abs}$.

Since $2|U|=\varrho D\le n$, (V1) and (V2) of Definition~\ref{gls:vortex} give
$2|U_\ell|\le|V_\ell|<m_*$ by induction,
so every typed extended subgraph of $\mathcal B[Z]$ has
fewer than $2m_*$ vertices. Let
$\mathcal L:=\{L\subseteq\mathcal B[Z]:L\text{ is marked }c\text{-wheel-divisible}\}$.
As $\mathcal B$ is physically injective and $\pi(V_\ell)=V_\ell$, the rim arcs of
$\mathcal B[V_\ell\cup U_\ell]$ have distinct physical images in $P[V_\ell]$, and
$H^0_{\mathcal B},H^K_{\mathcal B}$ are edge-disjoint. So each $L\in\mathcal L$ is
determined by its vertex set in $V_\ell\cup U_\ell$ and its set of rim arcs and spokes
among the at most $\binom{n_\ell}2+n_\ell u_\ell$ rim arcs and spokes of
$\mathcal B[V_\ell\cup U_\ell]$, and $|\mathcal L|\le2^{n_\ell^2+n_\ell}\le K_*$.

\paragraph{The fixed weightings.}
Every $v\in V$ satisfies $d_P(v)=D\ge(1/2+\alpha_0)n$, and $n/2\le D<n$. As in the
proof of Lemmas~\ref{lem:completion:marked-near:balance}--\ref{lem:completion:marked-near:packing} for the tuple $(V,U;V,U)$, we apply
Theorem~\ref{thm:four:successor-kernel} with $P$, $\pi$, $D$,
$\alpha/4$, $3d$ and $\varepsilon_*/16$ playing the roles of $G$, $\pi$, $D$, $\beta$,
$b$ and $\tau$. Its tuples correspond to the cycles of $\mathcal C^K_{c,3d}(P;V)$,
the family \eqref{eq:completion:parent-marked-cycles} with $A=V$, and the induced cycle
weighting $\lambda_V$ on $\mathcal C^K_{c,3d}(P;V)$ satisfies the positional vertex
estimates assumed in Lemma~\ref{lem:completion:marked-reference-loads} with $D$ and
$\varepsilon_*/16$ playing the roles of $D_A$ and $\tau$, and
$B_{\rm succ}^{-1}n^{2-c}\le\lambda_V(C)\le B_{\rm succ}n^{2-c}$ for every
$C\in\mathcal C^K_{c,3d}(P;V)$. Set $q:=t^2$, and define on $\mathcal C^K_{c,3d}(P;V)$
\begin{equation}
 \phi(C):=\frac{\lambda_V(C)}{D\,((c-1)q)^{c-1}p^{c-1}p_K}.
 \label{eq:completion:ambient-common-weighting}
\end{equation}
As $n/2\le D<n$,
$a_{\min}\le(c-1)q\le1$ and $p_{\min}\le p,p_K\le1$, we obtain
$B_{\rm com}^{-1}n^{1-c}\le\phi(C)\le B_{\rm com}n^{1-c}$ for every $C\in\mathcal C^K_{c,3d}(P;V)$.
We fix $\phi$ before drawing the marked random completion subgraph $\mathcal B$.
Below, Definition~\ref{gls:common-marked-cycle-estimates} is applied with $b=3d$, so its
family $\mathcal C^K_{c,b}(P;V)$ is $\mathcal C^K_{c,3d}(P;V)$.

\paragraph{Ambient neighborhoods for the absorbers.}
Let $\mathcal E_{\rm amb,raw}$ be the event that
\begin{equation}
 |B_R\cap N_{H^j_{\mathcal B}}(J_j)|\ge2\nu_{\rm abs}n,\qquad |U\cap N_{H^0_{\mathcal B}}(S_0)\cap N_{H^K_{\mathcal B}}(S_K)| \ge2\nu_{\rm abs}n.
\label{eq:completion:absorber-neighbourhoods:raw}
\end{equation}
The first inequality holds for every $j\in\{0,K\}$, $J_j\subseteq U$
with $|J_j|\le2$, and every set $B_R$ in
\eqref{eq:marked:absorber-row-patterns}, evaluated in the rim graphs
$R^0_{\mathcal B},R^K_{\mathcal B}$ with all the roots specified there.
The second holds for disjoint $S_0,S_K\subseteq V$ with nonempty
$(3d,\pi)$-separated union, whenever
\begin{equation*}
 (|S_0|\le c+5\text{ and }|S_K|\le1)
 \quad\text{or}\quad
 (|S_0|\le c+4\text{ and }|S_K|\le2).
\end{equation*}

We apply Lemma~\ref{lem:pr:marked-realisation} with $c+6$ and
$\eta_{\rm amb}/2$ playing the roles of $h$ and $\varepsilon$. For the first inequality in
\eqref{eq:completion:absorber-neighbourhoods:raw}, use the rim
neighborhoods in \eqref{eq:marked:absorber-row-patterns} and the
at most two spoke roots in $J_j$. Fix a row and its parameters in
\eqref{eq:marked:absorber-row-patterns}. Let $r_0,r_K$ count the
unmarked and marked rim conditions in that displayed intersection,
and let $\overline B_R$ be the intersection
obtained by replacing $R^0,R^K$ with $\overline R^0,\overline R^K$.
The row estimate gives, simultaneously for all these roots,
$|B_R\cap N_{H^j_{\mathcal B}}(J_j)|=p^{r_0}p_K^{r_K}s_j^{|J_j|}|\overline B_R|\pm \eta_{\rm amb}n/2$,
where $r_0+r_K\le2$ and $(s_0,s_K):=(s,t)$.

When $r_0+r_K=2$, the required physical edges are distinct by
the exclusions in~\eqref{eq:marked:absorber-row-patterns}. Before distance and loop
exclusions, each intersection defining $\overline B_R$ has at least
$2\alpha n$ vertices: it is an intersection of at most two
neighborhoods in $P$, or their common inverse image under $\pi$.
At most $2(6d+1)$ vertices are excluded. Since $p,p_K,s,t\ge p_{\rm abs}$, we have 
$|B_R\cap N_{H^j_{\mathcal B}}(J_j)| \ge2\alpha p_{\rm abs}^4n-2(6d+1)-\eta_{\rm amb}n/2 \ge2\nu_{\rm abs}n$.
To count the hubs adjacent in type $0$ to every vertex of $S_0$ and in type $K$ to every vertex of $S_K$ in~\eqref{eq:completion:absorber-neighbourhoods:raw}, we use
\eqref{eq:cn:marked-index-count} with the prescribed sets $S_0,S_K$.
Since $|S_0|+|S_K|\le c+6$ and $|U|\ge\kappa n$,
\begin{equation*}
|U\cap N_{H^0_{\mathcal B}}(S_0)\cap N_{H^K_{\mathcal B}}(S_K)| \ge(s^{|S_0|}t^{|S_K|}-\eta_{\rm amb}/2)|U|
\ge(\kappa p_{\rm abs}^{c+6}-\eta_{\rm amb}/2)n \ge2\nu_{\rm abs}n.
\end{equation*}
These bounds use $\eta_{\rm amb}\le\nu_{\rm abs}$ and
$2(6d+1)\le\nu_{\rm abs}n$, by \eqref{eq:completion:marked-absorber-hierarchy}
and~\eqref{eq:completion:marked-order-hierarchy}.
The lemma gives simultaneous estimates
over every displayed root and set, with failure at most $n^{-15}$
for sufficiently large $n$. Thus
$\Pr(\mathcal E_{\rm amb,raw}^c)\le n^{-15}$.

\paragraph{Common neighborhoods at two hubs.}
For two distinct hubs, the common type-$K$ and type-$0$ spoke
neighborhoods have expected sizes $qn$ and $(c-1)^2qn$,
respectively. For the common marked cycle estimates of
Definition~\ref{gls:common-marked-cycle-estimates}, we will
select an auxiliary subset of the common type-$0$ spoke neighborhood by including each of its vertices
independently with probability $1/(c-1)$, giving expected size
$(c-1)qn$. This auxiliary choice leaves $\mathcal B$ unchanged.

\begin{localclaim}\label{clm:completion:common}
Let $\mathcal E_{\rm comp,common}$ be the event that the random completion
subgraph $\mathcal B$ has the following property. For each pair of distinct
hubs $u,u'\in U$ there exists $\kappa^{u,u'}\in\{0,1\}^V$ such that
$(\kappa^{u,u'},\phi)$ satisfies the common marked cycle estimates at
$u,u'$ in $\mathcal B$ relative to $(P,\pi)$, with parameters
$(c,3d,q,\eta_{\rm com},\beta_{\rm com},B_{\rm com})$ and the fixed
function $\phi$ from \eqref{eq:completion:ambient-common-weighting}.
Then $\Pr(\mathcal E_{\rm comp,common}^c)\le n^{-15}$.
\end{localclaim}
\begin{proof}
Here, $D=2|U|/\varrho$, $P$ is $D$-regular and
$\delta(P)\ge(1/2+\alpha_0)n$.
The constants implicit in $O(\cdot)$ and $\Omega(\cdot)$ below depend only on
$c,d,\alpha_0,\varrho_*,s_*$ and $\eta_{\rm in}$, and in particular not on $P$, $\varrho$, $s$
or the arrays $(a_u,b_u)_{u\in U}$ satisfying \eqref{eq:completion:pair-feasibility}.
For $x\in V$ and $u\in U$, the events $xu\in E(H^K_{\mathcal B})$ and
$xu\in E(H^0_{\mathcal B})$ have probabilities $t=s/(c-1)$ and $s$,
respectively, by Definition~\ref{def:completion:marked-sample}
and Lemma~\ref{lem:interval:raw-law}. For fixed $u$, the values $\sigma_{\mathcal X}(xu)$ are jointly independent as
$x$ ranges over a $(3d,\pi)$-separated set, and the vectors $(\sigma_{\mathcal X}(xu))_{x\in V}$
are independent across hubs $u$. By Definition~\ref{def:completion:marked-sample},
the rim states $(C_e)_{e\in E(P)}$ are mutually independent and
independent of the joint family of variables $A_{u,a},G_{u,a},B_{u,x}$.

\paragraph{Potential loads with a common weighting.}
Before exposing the random completion subgraph $\mathcal B$, we fixed the function $\phi$ on
$\mathcal C^K_{c,3d}(P;V)$ defined in \eqref{eq:completion:ambient-common-weighting} from the weighting
$\lambda_V$.
For each pair of distinct hubs $u,u'\in U$, let
$(\kappa_v^{u,u'})_{v\in V}$ be independent Bernoulli variables
with mean $1/(c-1)$. The arrays are independent for different
pairs and independent of all the variables $C_e$, $A_{w,a}$, $G_{w,a}$ and $B_{w,x}$
that define $\mathcal B$. We fix a pair
$u,u'$ below and consider the sums $Z_{v,j}=Z_{v,j}(\mathcal B;\kappa^{u,u'},\phi)$
in \eqref{eq:loads:common-marked}.
The same function $\phi$ is used for every pair, with coefficient
bounds $B_{\rm com}^{-1}n^{1-c}$ and $B_{\rm com}n^{1-c}$.
The $c$ required rim arcs of a cycle $C\in\mathcal C^K_{c,3d}(P;V)$ have joint
probability $p^{c-1}p_K$. The required spokes to $u,u'$ from its free vertices,
the vertices other than $v$, together with $\kappa^{u,u'}_x=1$ for the free
vertices $x$ with $t_C(x)=0$, have joint probability $((c-1)q)^{c-1}$ in $Z_{v,K}$
and $q((c-1)q)^{c-2}$ in $Z_{v,0}$.
Hence these sums satisfy
\begin{equation*}
 \mathbb E Z_{v,K}=\frac1D\sum_{C:y_C=v}\lambda_V(C),\qquad
 \mathbb E Z_{v,0}=\frac1{(c-1)D}
       \sum_{C:v\in V(C)\setminus\{y_C\}}\lambda_V(C).
\end{equation*}
By the positional vertex estimates of $\lambda_V$, the cycles with $v$ at the marked head have total weight
$(1\pm\varepsilon_*/16)D$ under $\lambda_V$, and so do the cycles with $v$ at any one of the
other $c-1$ positions. A cycle passes through $v$ at most once, so the sum in
$\mathbb E Z_{v,0}$ is $(c-1)(1\pm\varepsilon_*/16)D$. Hence
$\mathbb E Z_{v,j}=1\pm\varepsilon_*/16$ for both types.
For each cycle $C$ in these sums, the product in \eqref{eq:loads:common-marked}
multiplies the indicators of its $c$ required rim arcs, of the $2(c-1)$ required spokes
from its free vertices to $u$ and $u'$, and of $\kappa^{u,u'}_x=1$ for each free vertex $x$
with $t_C(x)=0$. Both sums omit the indicators
of the two spokes at $v$, and $Z_{v,0}$ also omits $\kappa^{u,u'}_v$.

The sum $Z_{v,j}$ is a function of the independent states $C_e$, $e\in E(P)$, of the
$6n$ spoke variables $A_{w,a},G_{w,a},B_{w,x}$ with $w\in\{u,u'\}$, and of the $n$ thinning
variables $\kappa^{u,u'}_x$. As $\phi\le B_{\rm com}n^{1-c}$, the cycles of $\mathcal C^K_{c,3d}(P;V)$
through $v$ with a prescribed free vertex have total coefficient at most $c^2B_{\rm com}/n$, and those with
a prescribed arc between two free vertices have total coefficient at most
$c^2B_{\rm com}/n^2$. Here $v$ and the prescribed vertex or arc take at most $c^2$ choices
of positions in such a cycle.

Each $C_e$ realizes at most one of at most four typed arcs. If $e$ meets $\{v,\pi(v)\}$, such an
arc occurs in a cycle of $\mathcal C^K_{c,3d}(P;V)$ through $v$ only if $v$ is one of its auxiliary
endpoints, as $\pi(v)$ and $\pi^{-1}(v)$ are not vertices of such a cycle. It then prescribes one free
vertex. We include $\pi(v)$ because a marked
arc $x\to v$ uses the edge $\{x,\pi(v)\}$, by
\eqref{eq:physical:image-map}. So changing $C_e$ changes $Z_{v,j}$ by at most
$4c^2B_{\rm com}/n$ for the at most $2n$ edges $e$ meeting $\{v,\pi(v)\}$. For every other
edge $e$, no arc realized by $C_e$ has $v$ as an auxiliary endpoint. So such an arc
occurs in a cycle of $\mathcal C^K_{c,3d}(P;V)$ through $v$ only as an arc between two free vertices, and changing $C_e$ changes
$Z_{v,j}$ by at most $4c^2B_{\rm com}/n^2$. By Lemma~\ref{lem:interval:raw-law}, changing
one spoke variable changes $\sigma_{\mathcal X}(xw)$ for at most $3d+1$ vertices $x$. As
the two spokes at $v$ are omitted, this changes $Z_{v,j}$ by at most
$(3d+1)c^2B_{\rm com}/n$. Changing $\kappa^{u,u'}_x$ changes only the products of the cycles with
free vertex $x$, so it changes $Z_{v,j}$ by at most $c^2B_{\rm com}/n$. So the squared bounded-difference
constants sum to at most $C_{\rm bd}/n$, where $C_{\rm bd}:=7(3d+1)^2c^4B_{\rm com}^2$.
By McDiarmid's bounded-differences inequality
(Theorem~\ref{thm:prelim:bounded-differences}), each of these sums deviates from its mean
by at least $\eta_{\rm in}/2$ with probability at most
$2\exp(-\eta_{\rm in}^2n/(2C_{\rm bd}))$. A union bound over $v\in V$ and $j\in\{0,K\}$,
together with $\varepsilon_*/16\le\eta_{\rm in}/2$, gives $Z_{v,j}=1\pm \eta_{\rm in}$ for all these
roots, with failure probability at most $4n\exp(-\eta_{\rm in}^2n/(2C_{\rm bd}))$ per
hub pair. The estimate for $Z_{v,0}$ also holds when $\kappa^{u,u'}_v=0$.

\paragraph{Class sizes and cycle and path counts.}
Let
\begin{equation*}
    A_0:=N_{H^K_{\mathcal B}}(u)\cap N_{H^K_{\mathcal B}}(u'), \qquad
    B_0:=\{x\in N_{H^0_{\mathcal B}}(u)\cap N_{H^0_{\mathcal B}}(u'): \kappa^{u,u'}_x=1\}
\end{equation*}
be the sets of Definition~\ref{gls:common-marked-cycle-estimates} for the array
$\kappa^{u,u'}$. The membership probabilities are $q=t^2$ and $s^2/(c-1)=(c-1)q$.
The sizes $|A_0|$ and $|B_0|$ are functions of the variables $A_{w,a},G_{w,a},B_{w,x}$
for $w\in\{u,u'\}$ and of the independent thinning variables $\kappa^{u,u'}_x$, $x\in V$.
There are $O_d(n)$ such variables, each changing a size by at most $O_d(1)$. So
McDiarmid's bounded-differences inequality (Theorem~\ref{thm:prelim:bounded-differences})
gives $|A_0|=qn\pm\eta_{\rm in}n/4$ and $|B_0|=(c-1)qn\pm\eta_{\rm in}n/4$, except with
probability $e^{-\Omega(n)}$.

For the counts, we apply Lemma~\ref{lem:completion:marked-reference-configurations} to
$\mathcal B$ with $4\alpha$ playing the role of $\alpha$. Its hypotheses hold, as
$|U|=\varrho D/2$ gives $\kappa n\le|U|\le n$, and
$\delta(P)\ge(1/2+\alpha_0)n\ge(1/2+4\alpha)n$. With probability at least
$1-n^{-20}$, it gives, for all pairs of distinct hubs simultaneously,
\begin{equation*}
 |\mathcal C(u,u')|\ge16\beta_{\rm pack}n^c,\qquad
 |\mathcal F_j(v,v';u,u')|\ge16\beta_{\rm pack}n^{c-1}
 \quad(v\ne v'\in V,\ j\in\{0,K\}).
\end{equation*}
Fix an outcome of $\mathcal B$ with these bounds. The array $\kappa^{u,u'}$ is independent
of $\mathcal B$. A cycle of $\mathcal C(u,u')$ has its marked head in $A_0$, and it belongs
to $\mathcal C^{A_0,B_0}(u,u')$ if and only if $\kappa^{u,u'}_x=1$ for its other
$c-1$ vertices $x$. A tuple of $\mathcal F_j(v,v';u,u')$ belongs to
$\mathcal F_j^{A_0,B_0}(v,v';u,u')$ if and only if $\kappa^{u,u'}_{z_i}=1$ for its entries
$z_i$ with type-$0$ spokes. These are all $c-1$ entries when $j=K$, and all entries except
$z_3$ when $j=0$. No thinning variable is tested at the roots $v,v'$. So each cycle and each tuple is
retained with probability at least $(c-1)^{1-c}$. As
$\beta_{\rm com}=8\beta_{\rm pack}(c-1)^{1-c}$, the expected numbers of retained cycles and
of retained tuples are at least $2\beta_{\rm com}n^c$ and $2\beta_{\rm com}n^{c-1}$.
Changing one variable $\kappa^{u,u'}_x$ changes the number of retained cycles by at most
$cn^{c-1}$, a bound on the number of cycles of $\mathcal C^K_{c,3d}(P;V)$ through $x$, and the number of retained
tuples by at most $cn^{c-2}$. By McDiarmid's bounded-differences inequality (Theorem~\ref{thm:prelim:bounded-differences}), each of
these numbers is less than half the lower bound on its expectation with conditional
probability at most $2\exp(-2\beta_{\rm com}^2n/c^2)$. This gives the two count inequalities in
\eqref{eq:common:weight-count-input} with coefficient $\beta_{\rm com}$.
The union bound ranges over the hub pairs, the roots $v$ of the
loads, and the distinct pairs $v,v'$ and types $j$ of the path
counts. There are $O(n^4)$ choices in total.

\paragraph{Choice of $\kappa^{u,u'}$ for every hub pair.}
In the joint sampling of $\mathcal B$ and the arrays $\kappa^{u,u'}$,
the probability that any of the preceding estimates fails is at most
$n^{O(1)}e^{-\Omega(n)}+n^{-20}\le n^{-15}$, by \eqref{eq:completion:marked-order-hierarchy}.
Whenever they all hold, the sampled arrays supply the required choice for every hub
pair in $\mathcal B$, since $\eta_{\rm in}\le\eta_{\rm com}$ by
\eqref{eq:completion:marked-absorber-hierarchy}. Thus
$\Pr(\mathcal E_{\rm comp,common}^c)\le n^{-15}$.
\end{proof}

Let $\mathcal E_{\rm amb}:=\mathcal E_{\rm amb,raw}\cap\mathcal E_{\rm comp,common}$.
By the bound on $\Pr(\mathcal E_{\rm amb,raw}^c)$ above and
Claim~\ref{clm:completion:common},
$\Pr(\mathcal E_{\rm amb}^c)\le2n^{-15}\le n^{-12}$ for sufficiently
large $n$.

\paragraph{Absorbers in $\mathcal B$.}
Fix an outcome in $\mathcal E_{\rm amb}$.
By Definition~\ref{def:completion:marked-sample} and the paragraph after it, $\mathcal B$
is physically injective, its physical rim images lie in $P$, and every rim arc
$x\to y$ satisfies $\operatorname{dist}_\pi(x,y)>3d$, as
Theorem~\ref{thm:new:marked-relative-absorber} requires with $\mathcal B$ playing the
role of $\mathcal Q$.
On $\mathcal E_{\rm amb,raw}$, \eqref{eq:completion:absorber-neighbourhoods:raw}
implies the vertex and hub neighborhood inequalities
\eqref{eq:marked:absorber-vertex-input} and
\eqref{eq:marked:absorber-hub-input} with $\nu_{\rm abs}$ playing the role of $\nu$, for every
choice of vertices and sets specified there.

On $\mathcal E_{\rm comp,common}$, Claim~\ref{clm:completion:common}
provides, for all distinct $u,u'\in U$, an array
$\kappa^{u,u'}\in\{0,1\}^V$ such that $(\kappa^{u,u'},\phi)$ satisfies the common marked
cycle estimates at $u,u'$ with parameters
$(c,3d,q,\eta_{\rm com},\beta_{\rm com},B_{\rm com})$, with the same weighting $\phi$ for
all pairs. Since $t\ge p_{\min}\ge p_{\rm abs}$, we have $q=t^2\ge p_{\rm abs}^2$.
With $q$ and $\phi$ playing the roles of $q_{u,u'}$ and $\phi_{u,u'}$ for every pair, these
estimates verify condition~\ref{item:marked-relative-absorber:common}
of Theorem~\ref{thm:new:marked-relative-absorber} with $p_{\rm abs}$, $\eta_{\rm com}$,
$\beta_{\rm com}$ and $B_{\rm com}$ playing the roles of $p_*$, $\eta_0$, $\beta$ and
$B_\omega$.

\paragraph{Reservation of the terminal absorbers.}
By \eqref{eq:completion:marked-order-hierarchy}, $M_*\ge K_*N_*$.
We construct the absorbers in a fixed order $\prec$ on $\mathcal L$. When constructing
$A_L$, we exclude the vertices $I_0:=\bigcup_{L'\prec L}N_{L'}$, where
$N_{L'}:=V(A_{L'})\setminus V(L')$, and let $F_0:=\varnothing$. Then
$|I_0|\le K_*M_{\rm one}\le M_*$, by the bound on $|N_{L'}|$ below.
Theorem~\ref{thm:new:marked-relative-absorber}, with the parameters used for
$M_{\rm one}$ and with $V_1$, $U_1$ and $M_*$ playing the roles of $I_V$, $I_U$
and $f$, gives absorbers $A_L\subseteq\mathcal B$ for all $L\in\mathcal L$.
Its conditions on $I_V,I_U$ hold since
$|V_1|,|U_1|\le\epsilon n\le\epsilon_{\rm abs}n$, by \eqref{eq:completion:marked-absorber-hierarchy}.
Each application gives
\begin{equation*}
 |N_L|\le M_{\rm one},\quad
 N_L\cap(V_1\cup U_1\cup I_0)=\varnothing,\quad
 E_{\rm phys}(A_L)\cap E_{\rm phys}(L)=\varnothing,\quad
 E(A_L[V(L)])=\varnothing,
\end{equation*}
and $A_L$ and $A_L\cup L$ have marked $c$-wheel decompositions.
Let $\mathcal A:=\bigcup_{L\in\mathcal L}A_L$.
Every rim arc of $A_L$ has an auxiliary endpoint in $N_L$ and every spoke of $A_L$ meets
$N_L$, as $E(A_L[V(L)])=\varnothing$. The sets $N_L$ are pairwise disjoint and disjoint
from $V_1\cup U_1$, which contains $V(L')$ for every $L'\in\mathcal L$. So no two absorbers
share a typed rim arc or a spoke, and $\mathcal A[V_1\cup U_1]=\varnothing$.
Distinct typed rim arcs of $\mathcal B$ have distinct physical images, and
$H^0_{\mathcal B}$ and $H^K_{\mathcal B}$ are edge-disjoint, so the absorbers have pairwise
disjoint physical edge sets.
As typed extended subgraphs of $\mathcal B$, the graphs $A_L$, $A_L\cup L$, $\mathcal A$ and
$\mathcal A\cup L$ are physically injective and
satisfy~\eqref{eq:completion:successor-disjointness}.
Moreover, $|V(A_L)|\le|V(L)|+|N_L|<2m_*+M_{\rm one}=N_*$, so
$\sum_{L\in\mathcal L}|V(A_L)|\le K_*N_*\le M_*$.
Every $L\in\mathcal L$ is contained in $\mathcal B[Z]$, and
$\pi(V_\ell)=V_\ell$, so its physical edges lie inside $Z\subseteq V_1\cup U_1$. Since
$\mathcal A[V_1\cup U_1]=\varnothing$ and $\pi(V_1)=V_1$, no physical edge of $\mathcal A$
does. Hence $E_{\rm phys}(\mathcal A)\cap E_{\rm phys}(L)=\varnothing$ for every such $L$.
For each $L\in\mathcal L$, a marked $c$-wheel decomposition of $\mathcal A\cup L$ is
obtained by combining the decomposition of $A_L\cup L$ with those of $A_{L'}$ for
$L'\in\mathcal L\setminus\{L\}$.
As $|V(\mathcal A)|\le\sum_{L\in\mathcal L}|V(A_L)|\le M_*=M_{\rm abs}$,
$\mathcal A[I\cup J]=\mathcal A[V_1\cup U_1]=\varnothing$ and
$\Pr(\mathcal E_{\rm amb})\ge1-n^{-12}$, this proves the lemma.
\end{proof}

\part{Preparing and grouping the prescribed factors}
\label{part:main-proof}

This part proves the preparation propositions (Propositions~\ref{prop:family:ordinary-preparation}
and~\ref{prop:family:long-preparation}) and Lemmas~\ref{lem:family:single-copy}
and~\ref{lem:family:partition}, the four results stated in
Section~\ref{sec:main:reduction}, which Section~\ref{sec:family:conclusion}
uses to prove Theorem~\ref{thm:family:fixed-set}.
Sections~\ref{sec:overview:assembly}, \ref{sec:overview:most-complement}
and~\ref{sec:overview:rest-complement} outline their proofs.

The first three sections provide lemmas for the preparation proofs. The first
chooses paths in the factors and describes the subgraphs still to be embedded before the completion.
Lemmas~\ref{lem:simp:orientation-routing}
and~\ref{lem:new:marked-indegree-correction} give balanced orientations and
exact marked indegrees, and Lemma~\ref{lem:new:prescribed-embedding} embeds
these subgraphs with prescribed vertex images.

Section~\ref{sec:family:ordinary-preparation} sets up the candidate wheels of
both preparation proofs and proves
Proposition~\ref{prop:family:ordinary-preparation}, and
Section~\ref{sec:family:long-preparation} proves
Proposition~\ref{prop:family:long-preparation}. Both proofs proceed in the
same order: sampling, approximate packing, embedding the rest of the unreserved
parts, and completion by
Proposition~\ref{prop:completion:ordinary-construction}
or~\ref{prop:completion:marked-construction}, respectively. The ordinary proof
reserves some cycles for completion before sampling, and the long proof chooses
the paths reserved for completion after the approximate packing.

The next two sections prove Lemma~\ref{lem:family:single-copy} by applying the
ordinary or the long-cycle preparation proposition
(Proposition~\ref{prop:family:ordinary-preparation} or~\ref{prop:family:long-preparation})
with $\varrho=1$ to copies of one factor, and
Lemma~\ref{lem:family:partition} by local switchings, which avoid the edges that
must stay in their class. Keevash and Staden
use the blow-up lemma and local switchings, respectively, in a typical
digraph~\cite[Lemmas~9.2 and~9.1]{KeevashStaden2022}.

The preparation proofs follow the outline of the proof of Keevash and
Staden~\cite[Section~9.2]{KeevashStaden2022}: an approximate packing from a
hypergraph matching~\cite[Lemma~7.1]{KeevashStaden2022}, a greedy embedding of
what the packing leaves outside the reserved parts, and an exact decomposition
of the remaining auxiliary graph~\cite[Lemmas~8.2 and~8.3]{KeevashStaden2022}.
The details differ. Our wheel weights come from
Theorems~\ref{thm:four:dense-spread} and~\ref{thm:four:successor-kernel}, not
from typicality as in~\cite[Sections~6 and~7]{KeevashStaden2022}. Unlike
theirs, our greedy stage must also cover some edges of the graph $S$ in which the factors are
embedded and, at some hubs,
some vertices, which we prescribe in
advance
(Lemmas~\ref{lem:new:prescribed-positions}
and~\ref{lem:new:prescribed-edge-assignment}). Keevash and Staden delete some of their sampled intervals~\cite[Section~4]{KeevashStaden2022}. We keep ours, and in the long class we repair the resulting imbalance of in- and outdegrees by changing the types of some arcs, which moves the auxiliary heads of these arcs so that the auxiliary in- and outdegrees agree (Lemma~\ref{lem:new:marked-indegree-correction}). The completion
uses Propositions~\ref{prop:completion:ordinary-construction}
and~\ref{prop:completion:marked-construction} instead of their decomposition
theorems~\cite[Theorems~3.1 and~3.3]{KeevashStaden2022}. On a set of vertices and hubs fixed before sampling, the approximate
packing and the greedy embedding leave exactly the edges and spokes of the
random completion subgraph.

\section{Choosing paths and reconstructing the prescribed factor}
\label{sec:family:reconstruction}

Lemma~\ref{lem:reconstruction:reserved-paths} chooses, in each prescribed
factor, paths that remain vertex-disjoint when extended by two edges at each end.
Lemma~\ref{lem:images:residual-structure} describes the subgraph of such a
factor still to be embedded after the approximate packing and before the completion, and
Lemma~\ref{lem:images:residual-prescriptions} combines the selected cycle and
path embeddings with the prescribed vertex images into an injective map for
each factor. Both preparation proofs use these three lemmas.
Lemma~\ref{lem:reconstruction:paths}, used in the proof of
Proposition~\ref{prop:family:long-preparation}, shows that in the marked $c$-wheel decomposition of the completion host, the
physical rim edges of the wheels at each hub form vertex-disjoint paths, one for
each completion interval $I$ at that hub, from the first vertex of $I$ to its
terminal successor. These paths are
joined there to the embedded unreserved parts of the prescribed factors.

As Keevash and Staden do for the paths that they allocate in a factor~\cite[proof of Lemma~7.1 and Section~9.2]{KeevashStaden2022}, we extend
our paths by two edges at each end. But we cut them, all of length $cd$, from
consecutive blocks of $cd+5$ vertices, and each interval of our approximate
packing receives one of them, whose segments not selected by the packing stay in
the subgraph still to be embedded. Keevash and Staden instead allocate paths
of several lengths greedily, one for each path formed by the selected wheels at a
hub~\cite[proof of Lemma~7.1]{KeevashStaden2022}.
Lemma~\ref{lem:reconstruction:paths} corresponds to their passage from the
rims of the wheels at a hub to vertex-disjoint
paths~\cite[Section~2 and proof of Lemma~8.3]{KeevashStaden2022}, with
$S_w\cap B_w=\varnothing$
(Definition~\ref{gls:interval-assignments-and-their-spoke-graphs}) playing the role
of condition~(ii) of their compatible families, but with a permutation $\pi$ and marked
$c$-wheels for any $c\ge3$ in place of a cyclic order and $8$-wheels.

\begin{lemma}
\label{lem:reconstruction:reserved-paths}
Let $c,d\in\mathbb N$.
Let $F$ be a $2$-factor, and let $C_1,\ldots,C_k$ be distinct specified
cycles of $F$ with lengths $h_1,\ldots,h_k$, where $k\ge0$.
Let $m\ge0$ be an integer.
Suppose $m\le\sum_{j=1}^k\left\lfloor h_j/(cd+5)\right\rfloor$. Then there are paths
$P_i\subseteq\widehat P_i\subseteq\bigcup_{j=1}^k C_j$ for $i\in[m]$
such that $|E(P_i)|=cd$, $\widehat P_i$ extends $P_i$ by two
edges at each end along its cycle, and the paths
$\widehat P_1,\ldots,\widehat P_m$ are vertex-disjoint.
\end{lemma}
\begin{proof}
List the vertices of each $C_j$ in a cyclic order, which is the given one when
$C_j$ is directed, and divide each list into consecutive blocks of $cd+5$
vertices, discarding any shorter final block. The assumed bound on $m$ allows us
to choose $m$ distinct complete blocks. In the $i$th chosen block
$z_0,\ldots,z_{cd+4}$, let $P_i:=z_2\cdots z_{cd+2}$, a path of length $cd$, and
let $\widehat P_i:=z_0\cdots z_{cd+4}$, which extends $P_i$ by two edges at each
end. The paths $\widehat P_i$ lie in distinct blocks and hence are
vertex-disjoint.
\end{proof}
In both preparations, Lemma~\ref{lem:reconstruction:reserved-paths} is applied
to cycles longer than a cutoff. If $L\ge1$ is an integer and each $C_j$ has
length greater than $L$, then $k\le\sum_{j=1}^kh_j/L$. Thus, whenever
$5/(cd+5)+cd/L\le\nu/2$, the number of complete blocks of $cd+5$ vertices
satisfies
\[
 \sum_{j=1}^k\left\lfloor\frac{h_j}{cd+5}\right\rfloor
 \ge \sum_{j=1}^k\frac{h_j}{cd+5}-\sum_{j=1}^k\frac{h_j}{L}
 \ge (1-\nu/2)\sum_{j=1}^k\frac{h_j}{cd}.
\]

\begin{definition}[Interval assignments and their spoke graphs]\label{gls:interval-assignments-and-their-spoke-graphs}
Let $V,U$ be disjoint finite sets and let $\pi$ be a permutation of $V$.
For each $w\in U$, let $\mathcal I_w$ be an indexed family of intervals of $\pi$
(Definition~\ref{gls:successor-intervals-and-extended-disjointness}). For such an
interval $I$, let $a_I$ be the vertex at which it starts, so that
$I^+=\pi^{|I|}(a_I)$. For each $w\in U$,
assume that the extended intervals $I\cup\{I^+\}$ corresponding to
distinct indices of $\mathcal I_w$ are disjoint.
Let $Y_w:=\bigcup_{I\in\mathcal I_w}I$ and
$B_w:=\{I^+:I\in\mathcal I_w\}$.

Let $S_w\subseteq V$ satisfy $Y_w\subseteq S_w$ and $S_w\cap B_w=\varnothing$.
We define
\begin{equation*}
E(H^{K}):=\{vw:w\in U,\ v\in Y_w\},\qquad
E(H^{0}):=\{vw:w\in U,\ v\in S_w\setminus Y_w\}.
\end{equation*}

The families $(\mathcal I_w)_{w\in U}$ and the sets $(S_w)_{w\in U}$
together form an \emph{interval assignment} on $(V,U,\pi)$.
Its spoke graphs $H^0,H^K$ are bipartite with parts $V,U$.
\end{definition}

Recall that for an auxiliary arc $e=x\to y$, the set $\operatorname{phys}(e)$
is $\{x,y\}$ in type $0$ and $\{x,\pi(y)\}$ in type $K$.

\Needspace{7\baselineskip}
\begin{lemma}
\label{lem:reconstruction:paths}
Let $c\ge3$ be an integer, and let $(\mathcal I_w),(S_w)$ be an interval
assignment on $(V,U,\pi)$ with spoke graphs $H^0,H^K$.
Let $\mathcal Q=(R^0,R^K,H^0,H^K)$ be a physically injective typed extended
graph on $(V,U,\pi)$ with a marked $c$-wheel decomposition $\mathcal P$.

For each $w\in U$ and $x\in Y_w$, the physical images of the rim arcs of the
wheel of $\mathcal P$ containing the marked spoke $xw$, read from its marked
head, form a walk from $x$ to $\pi(x)$. For an interval $I\in\mathcal I_w$, concatenate these
walks in the order of their starting vertices
$a_I,\pi(a_I),\ldots,\pi^{|I|-1}(a_I)$.
For each fixed $w$, this gives vertex-disjoint paths $(Q_{w,I})_{I\in\mathcal I_w}$ satisfying
\begin{equation*}
|E(Q_{w,I})|=c|I|,\qquad
Q_{w,I}:a_I\longrightarrow I^+,\qquad
\bigcup_{I\in\mathcal I_w}V(Q_{w,I})=S_w\cup B_w.
\end{equation*}
The underlying physical edge sets satisfy
\begin{equation*}
 \operatorname{phys}(E(R^0)\mathbin{\dot\cup}E(R^K))
 =\mathop{\dot\bigcup}_{w\in U}\ \mathop{\dot\bigcup}_{I\in\mathcal I_w}
       E_{\rm phys}(Q_{w,I}).
\end{equation*}

\end{lemma}
\begin{proof}
Fix $w\in U$. The wheels of $\mathcal P$ at $w$ partition the spokes at $w$,
which join $w$ to $S_w$, and each of them has exactly one marked spoke, which lies
in $H^K$. So these wheels are in bijection with $Y_w$, the wheel of $x\in Y_w$
being the one containing the marked spoke $xw$, and their auxiliary rim vertex
sets partition $S_w$. Write the auxiliary rim of the wheel of $x$ as
$(x,x_1,\ldots,x_{c-1},x)$, with its last arc marked. The physical images of
these arcs, taken in this order, form the walk
\begingroup\displaywidowpenalty=10000
\begin{equation*}
 x,x_1,\ldots,x_{c-1},\pi(x).
 \tag{U}\label{eq:reconstruction:walk}
\end{equation*}\endgroup
Removing the marked heads from the rim vertex sets shows that the internal
vertices $x_1,\ldots,x_{c-1}$ of these walks partition $S_w\setminus Y_w$. By
the definition of the intervals and the disjointness of the extended intervals,
$\pi(Y_w)=(Y_w\setminus\{a_I:I\in\mathcal I_w\})\mathbin{\dot\cup} B_w$. Hence, as
$B_w\cap S_w=\varnothing$ and the vertices of each extended interval are
distinct, $\pi(x)\notin\{x,x_1,\ldots,x_{c-1}\}$, and
\eqref{eq:reconstruction:walk} is a path of length $c$. Concatenating these
paths in interval order gives simple paths from $a_I$ to $I^+=\pi^{|I|}(a_I)$,
each of length $c|I|$. They use disjoint sets of vertices of
$S_w\setminus Y_w$, and the extended intervals are disjoint, so the paths at $w$
are vertex-disjoint and have vertex union $S_w\cup B_w$.

As $\mathcal Q$ is physically
injective, the wheel decomposition uses every auxiliary rim arc once, and
distinct arcs have distinct physical images. Hence the edge sets of the paths
$Q_{w,I}$ over all hubs partition
$\operatorname{phys}(E(R^0)\mathbin{\dot\cup} E(R^K))$.
\end{proof}

\subsection{Residual subgraphs and prescribed images}

\paragraph{Deleting selected segments.}
Let $c\ge3$ and $d\ge1$ be integers, and let $F$ be a vertex-disjoint union
of directed cycles of length at least three. Let $\mathcal P_1,\mathcal P_2$ be disjoint
families of directed paths of length $cd$ in $F$. Suppose their
two-edge extensions at both ends are simple and jointly vertex-disjoint.
Let $\mathcal D$ be a family of components of $F$ disjoint from these
paths. We write $P=(x_0(P),\ldots,x_{cd}(P))$ and call\phantomsection\label{gls:junctions-of-a-path} the vertices $x_{cj}(P)$,
$0\le j\le d$, the \emph{junctions} of $P$. For each $P\in\mathcal P_2$,
let $T(P)\subseteq\{0,\ldots,d-1\}$ be fixed. An index $j\in T(P)$ specifies
the selected segment $x_{cj}(P)\cdots x_{c(j+1)}(P)$.
Let $\mathcal P_2^{\rm sel}$ be the family of maximal selected subpaths,
namely the paths $x_{cs}(P)\cdots x_{ct}(P)$
for $P\in\mathcal P_2$ and maximal consecutive sets
$\{s,\ldots,t-1\}\subseteq T(P)$.
For a path $R$, let $\partial R$ be the set of its endpoints and
write $\operatorname{int}(R):=V(R)\setminus\partial R$.
Let $\mathcal P^{\rm del}:=\mathcal P_1\cup\mathcal P_2^{\rm sel}$. We define
\begin{equation}
\begin{aligned}
 V(Q)&:=V(F)\setminus\left(V(\bigcup\mathcal D)
                    \cup\bigcup_{R\in\mathcal P^{\rm del}}\operatorname{int}(R)\right),\\
 E(Q)&:=E(F)\setminus\left(E(\bigcup\mathcal D)
                    \cup\bigcup_{R\in\mathcal P^{\rm del}}E(R)\right),\\
 A_0&:=\bigcup_{P\in\mathcal P_1}\partial P
       \cup\left(V(Q)\cap\bigcup_{P\in\mathcal P_2}
                           \{x_{cj}(P):0\le j\le d\}\right).
\end{aligned}
\label{eq:images:residual-domains}
\end{equation}
Thus, for $P\in\mathcal P_2$ and $0<j<d$, the vertex $x_{cj}(P)$ remains in $A_0$ precisely
when $j-1\notin T(P)$ or $j\notin T(P)$. For families indexed by $w$,
we attach a subscript $w$ to the corresponding objects, writing $Q_w$ and $A_w^0$
for $Q$ and $A_0$, respectively. Every component in $\mathcal D$ is deleted in
forming $Q$, as $V(Q)$ excludes $V(\bigcup\mathcal D)$.

\begin{figure}[htbp]
\centering
\begin{tikzpicture}[x=1cm,y=1cm,font=\small,>=stealth,
 dot/.style={circle,fill=black,inner sep=1.5pt},
 first/.style={blue!65!black,thick},
 second/.style={red!70!black,thick,dashed},
 shared/.style={green!35!black,very thick},
 spoke/.style={black!45,thin},
 tag/.style={fill=white,inner sep=1pt,font=\scriptsize}]
\node[anchor=west] at (-.8,1.15) {$P\in\mathcal P_2$, $c=3$, $d=5$, $T(P)=\{0,1,3\}$};
\draw[first,very thick,->] (0.0,0)--(0.8,0);
\draw[first,very thick,->] (0.8,0)--(1.6,0);
\draw[first,very thick,->] (1.6,0)--(2.4000000000000004,0);
\draw[first,very thick,->] (2.4000000000000004,0)--(3.2,0);
\draw[first,very thick,->] (3.2,0)--(4.0,0);
\draw[first,very thick,->] (4.0,0)--(4.800000000000001,0);
\draw[black,thick,->] (4.800000000000001,0)--(5.6000000000000005,0);
\draw[black,thick,->] (5.6000000000000005,0)--(6.4,0);
\draw[black,thick,->] (6.4,0)--(7.2,0);
\draw[first,very thick,->] (7.2,0)--(8.0,0);
\draw[first,very thick,->] (8.0,0)--(8.8,0);
\draw[first,very thick,->] (8.8,0)--(9.600000000000001,0);
\draw[black,thick,->] (9.600000000000001,0)--(10.4,0);
\draw[black,thick,->] (10.4,0)--(11.200000000000001,0);
\draw[black,thick,->] (11.200000000000001,0)--(12.0,0);
\node[dot] at (0.0,0) {};
\node[below,black,font=\scriptsize] at (0.0,0) {$x_{0}(P)$};
\node[dot] at (0.8,0) {};
\node[dot] at (1.6,0) {};
\node[dot] at (2.4000000000000004,0) {};
\node[below,black,font=\scriptsize] at (2.4000000000000004,0) {$x_{3}(P)$};
\node[dot] at (3.2,0) {};
\node[dot] at (4.0,0) {};
\node[dot] at (4.800000000000001,0) {};
\node[below,black,font=\scriptsize] at (4.800000000000001,0) {$x_{6}(P)$};
\node[dot] at (5.6000000000000005,0) {};
\node[dot] at (6.4,0) {};
\node[dot] at (7.2,0) {};
\node[below,black,font=\scriptsize] at (7.2,0) {$x_{9}(P)$};
\node[dot] at (8.0,0) {};
\node[dot] at (8.8,0) {};
\node[dot] at (9.600000000000001,0) {};
\node[below,black,font=\scriptsize] at (9.600000000000001,0) {$x_{12}(P)$};
\node[dot] at (10.4,0) {};
\node[dot] at (11.200000000000001,0) {};
\node[dot] at (12.0,0) {};
\node[below,black,font=\scriptsize] at (12.0,0) {$x_{15}(P)$};
\draw[dashed] (-.45,0)--(0,0);\draw[dashed] (12,0)--(12.45,0);
\draw[black!20,dotted] (0.0,-2)--(0.8,-2);
\draw[black!20,dotted] (0.8,-2)--(1.6,-2);
\draw[black!20,dotted] (1.6,-2)--(2.4000000000000004,-2);
\draw[black!20,dotted] (2.4000000000000004,-2)--(3.2,-2);
\draw[black!20,dotted] (3.2,-2)--(4.0,-2);
\draw[black!20,dotted] (4.0,-2)--(4.800000000000001,-2);
\draw[black,thick,->] (4.800000000000001,-2)--(5.6000000000000005,-2);
\draw[black,thick,->] (5.6000000000000005,-2)--(6.4,-2);
\draw[black,thick,->] (6.4,-2)--(7.2,-2);
\draw[black!20,dotted] (7.2,-2)--(8.0,-2);
\draw[black!20,dotted] (8.0,-2)--(8.8,-2);
\draw[black!20,dotted] (8.8,-2)--(9.600000000000001,-2);
\draw[black,thick,->] (9.600000000000001,-2)--(10.4,-2);
\draw[black,thick,->] (10.4,-2)--(11.200000000000001,-2);
\draw[black,thick,->] (11.200000000000001,-2)--(12.0,-2);
\node[circle,draw=orange!70!black,fill=white,thick,inner sep=2pt] at (0.0,-2) {};
\node[below,black,font=\scriptsize] at (0.0,-2) {$x_{0}(P)$};
\draw[black!25] (0.74,-2.06)--(0.8600000000000001,-1.94) (0.74,-1.94)--(0.8600000000000001,-2.06);
\draw[black!25] (1.54,-2.06)--(1.6600000000000001,-1.94) (1.54,-1.94)--(1.6600000000000001,-2.06);
\draw[black!25] (2.3400000000000003,-2.06)--(2.4600000000000004,-1.94) (2.3400000000000003,-1.94)--(2.4600000000000004,-2.06);
\node[below,black!30,font=\scriptsize] at (2.4000000000000004,-2) {$x_{3}(P)$};
\draw[black!25] (3.14,-2.06)--(3.2600000000000002,-1.94) (3.14,-1.94)--(3.2600000000000002,-2.06);
\draw[black!25] (3.94,-2.06)--(4.06,-1.94) (3.94,-1.94)--(4.06,-2.06);
\node[circle,draw=orange!70!black,fill=white,thick,inner sep=2pt] at (4.800000000000001,-2) {};
\node[below,black,font=\scriptsize] at (4.800000000000001,-2) {$x_{6}(P)$};
\node[dot] at (5.6000000000000005,-2) {};
\node[dot] at (6.4,-2) {};
\node[circle,draw=orange!70!black,fill=white,thick,inner sep=2pt] at (7.2,-2) {};
\node[below,black,font=\scriptsize] at (7.2,-2) {$x_{9}(P)$};
\draw[black!25] (7.94,-2.06)--(8.06,-1.94) (7.94,-1.94)--(8.06,-2.06);
\draw[black!25] (8.74,-2.06)--(8.860000000000001,-1.94) (8.74,-1.94)--(8.860000000000001,-2.06);
\node[circle,draw=orange!70!black,fill=white,thick,inner sep=2pt] at (9.600000000000001,-2) {};
\node[below,black,font=\scriptsize] at (9.600000000000001,-2) {$x_{12}(P)$};
\node[dot] at (10.4,-2) {};
\node[dot] at (11.200000000000001,-2) {};
\node[circle,draw=orange!70!black,fill=white,thick,inner sep=2pt] at (12.0,-2) {};
\node[below,black,font=\scriptsize] at (12.0,-2) {$x_{15}(P)$};
\draw[dashed] (-.45,-2)--(0,-2);\draw[dashed] (12,-2)--(12.45,-2);

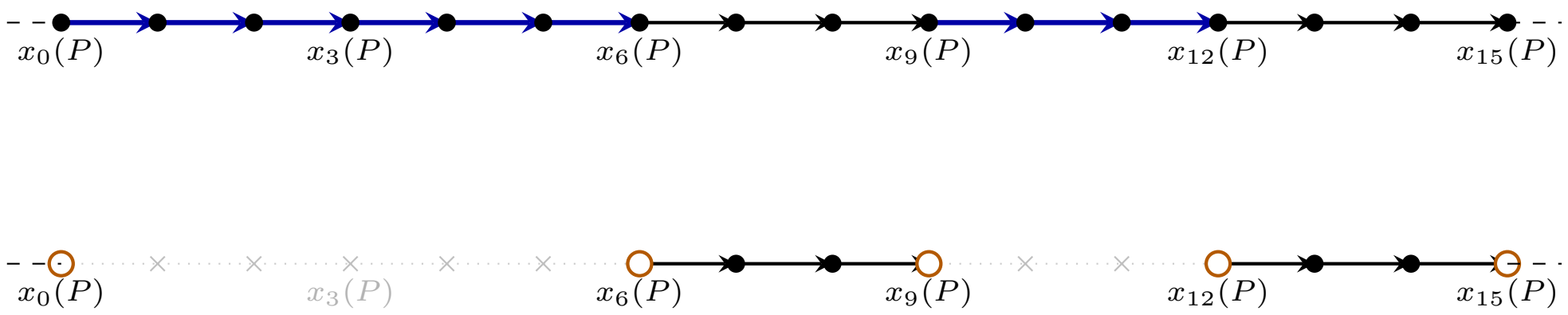
\node[anchor=west] at (-.8,-3.05)
 {Circled vertices: $A_0\cap V(P)=\{x_j(P):j\in\{0,6,9,12,15\}\}$};
\node[anchor=west] at (-.8,-3.7)
 {Three selected segments; two maximal selected subpaths; seven internal vertices deleted.};

\end{tikzpicture}
\caption{Deleting selected segments of a directed path.
The blue segments form two maximal selected subpaths, whose edges and
internal vertices are deleted in the lower row.
The junction $x_3(P)$ is deleted, whereas the circled vertices form
$A_0\cap V(P)$. Dashed continuations lie outside $P$.}
\label{fig:reconstruction:residual-domains}
\end{figure}

Figure~\ref{fig:reconstruction:residual-domains} illustrates the
vertices retained when consecutive selected segments are deleted.

\begin{lemma}
\label{lem:images:residual-structure}
Let $Q$ and $A_0$ be as in \eqref{eq:images:residual-domains}. Let
\begin{equation*}
 m_i:=|\mathcal P_i|\quad(i=1,2),\qquad
 q:=\sum_{P\in\mathcal P_2}|T(P)|,\qquad
 h:=|\mathcal P_2^{\rm sel}|,\qquad b^{\rm miss}:=dm_2-q.
\end{equation*}
Then $A_0\subseteq V(Q)$ is independent in $Q$,
and every component of $Q$ is a
directed path, an isolated vertex or a directed cycle of length at least three.
Moreover,
\begin{equation}
\begin{aligned}
 |V(Q)|&=|V(F)|-|V(\textstyle\bigcup\mathcal D)|-(cd-1)m_1-cq+h,\\
 |A_0|&=2m_1+m_2+b^{\rm miss}+h,\\
 e(Q)&=|V(Q)|-(m_1+h)=|V(Q)|-|\mathcal P^{\rm del}| \ge |V(Q)|-|A_0|,
\end{aligned}
\label{eq:images:remainder-counts}
\end{equation}
\begin{equation}
 |h-m_2|\le b^{\rm miss},\qquad
 |A_0|\le2(m_1+m_2)+2b^{\rm miss},
 \label{eq:images:partial-count-bounds}
\end{equation}
and
\begin{equation}
 |V(Q)\setminus A_0|=|V(F)|-|V(\textstyle\bigcup\mathcal D)|-(cd+1)(m_1+m_2)+(c-1)b^{\rm miss}.
 \label{eq:images:full-selection-comparison}
\end{equation}
\end{lemma}
\begin{proof}
Every component of $F$ is a cycle, so $F$ and $\bigcup\mathcal D$ have as many
edges as vertices. Each path in
$\mathcal P_1$ contributes $cd$ deleted edges and $cd-1$ deleted vertices, and the $h$
maximal selected subpaths contribute $cq$ deleted edges and $cq-h$ deleted vertices in
total. As the deleted paths are vertex-disjoint and avoid $\mathcal D$, these counts give
$|V(Q)|$ and $e(Q)$ in \eqref{eq:images:remainder-counts}, and the endpoints of the paths
in $\mathcal P_1$ lie in $V(Q)$, so $A_0\subseteq V(Q)$.
A path with $q_P$ selected segments in $h_P$ maximal selected subpaths loses $q_P-h_P$
of its $d+1$ junctions, leaving $1+(d-q_P)+h_P$ of them.
Together with the two endpoints of each path in $\mathcal P_1$,
this proves the formula for $|A_0|$.

If $q_P>0$, the $h_P$ maximal selected subpaths are separated by
at least $h_P-1$ unselected segments, so $h_P-1\le d-q_P$.
If $q_P=0$, then $h_P=0$ and $1\le d$.
Thus $|h_P-1|\le d-q_P$.
Summing gives $|h-m_2|\le b^{\rm miss}$, which with the formula for $|A_0|$
proves \eqref{eq:images:partial-count-bounds}. Subtracting the formula for $|A_0|$ from
that for $|V(Q)|$, with $q=dm_2-b^{\rm miss}$ and $A_0\subseteq V(Q)$,
proves \eqref{eq:images:full-selection-comparison}.

On each path in $\mathcal P_1\cup\mathcal P_2$, consecutive vertices of $A_0$
are at least $c$ edges apart along the path.
The neighbor immediately before or after the path lies outside every
path in these families, since their two-edge extensions are simple and
pairwise vertex-disjoint. Hence no edge of $F$ joins two vertices of $A_0$.
Deleting paths from cycles gives the stated component types. Finally, the
formula for $|A_0|$ gives $|A_0|-(m_1+h)=m_1+m_2+b^{\rm miss}\ge0$, which is the
final edge inequality in \eqref{eq:images:remainder-counts}.
\end{proof}

\paragraph{Prescribed images.}
Let $V,U$ be disjoint finite sets and let $\pi$ be a permutation of $V$.
For each $w\in U$, let $F_w,\mathcal P_{1,w},\mathcal P_{2,w},\mathcal D_w$
satisfy the disjointness and extension conditions above.
Let $\theta_{i,w}:\mathcal P_{i,w}\to\mathcal I_{i,w}$ be bijections to
families of intervals of $\pi$ of length $d$. With $a_I$ as in
Definition~\ref{gls:interval-assignments-and-their-spoke-graphs}, let
$a_j(I):=\pi^j(a_I)$ for $0\le j\le d$, so that $a_0(I)=a_I$ and $a_d(I)=I^+$.
Suppose that, for each $w\in U$, the extended intervals $I\cup\{I^+\}$ with
$I\in\mathcal I_{1,w}\mathbin{\dot\cup}\mathcal I_{2,w}$ are pairwise disjoint.
For $I\in\mathcal I_{2,w}$, let $T_{w,I}\subseteq\{0,\ldots,d-1\}$ be fixed.
In \eqref{eq:images:residual-domains}, let $T(P):=T_{w,\theta_{2,w}(P)}$.
For $F_w$, we prescribe the images of the vertices in $A_w^0$ by
\begin{equation*}
\begin{aligned}
 \phi_w(x_0(P))&:=a_0(\theta_{1,w}(P)),&
 \phi_w(x_{cd}(P))&:=\theta_{1,w}(P)^+
 &&(P\in\mathcal P_{1,w}),\\
 \phi_w(x_{cj}(P))&:=a_j(\theta_{2,w}(P))
 &&&&(P\in\mathcal P_{2,w},\ x_{cj}(P)\in A_w^0).
\end{aligned}
\end{equation*}
Let
\begin{equation*}
 E_w^{\rm end}:=\{a_0(I),I^+:I\in\mathcal I_{1,w}\cup\mathcal I_{2,w}\},\qquad
 B_w^{\rm miss}:=\bigcup_{I\in\mathcal I_{2,w}}
                    \{a_j(I):j\notin T_{w,I},\ 0\le j<d\}.
\end{equation*}
An\phantomsection\label{gls:unmarked-wheels} \emph{unmarked $r$-wheel} at a hub $w\in U$, for an integer $r\ge3$,
consists of a typed directed $r$-cycle $C$ all of whose arcs have type $0$ and of the unmarked spokes
$(vw,0)$ for $v\in V(C)$. Its physical edge set is
$E_{\rm phys}(C)\mathbin{\dot\cup}\{\{v,w\}:v\in V(C)\}$.
For a packing $\mathcal P_w$ of unmarked and marked wheels at hub
$w$, with pairwise disjoint physical edge sets, let
$S_w^j$ be the set of vertices $v$ for which a wheel of $\mathcal P_w$
uses the spoke $(vw,j)$, for $j\in\{0,K\}$.
For $x\in S_w^K$, let $R_{w,x}$ be the directed walk of length $c$ obtained
from the rim of the unique wheel using $(xw,K)$ by starting at $x$ and replacing
the head $x$ of the last arc by $\pi(x)$. For an unmarked wheel $W$, write
$C_W$ for its directed rim cycle.

\begin{lemma}
\label{lem:images:residual-prescriptions}
Under the hypotheses and with the notation of the preceding paragraph, let
$\mathcal P_w=\mathcal P_w^K\mathbin{\dot\cup}\mathcal P_w^0$ be, for each
$w\in U$, a packing of marked $c$-wheels and unmarked wheels with
directed rims at $w$, whose physical edge sets are pairwise disjoint.
Suppose
\begin{equation*}
 S_w^K=\bigcup_{I\in\mathcal I_{2,w}}\{a_j(I):j\in T_{w,I}\},\qquad
 S_w^0\cap\bigcup_{I\in\mathcal I_{1,w}\cup\mathcal I_{2,w}}
                    (I\cup\{I^+\})=\varnothing.
\end{equation*}
Let $\kappa_w:\mathcal P_w^0\to\mathcal D_w$ be a length-preserving injection,
which assigns the component $\kappa_w(W)$ to the rim of each
$W\in\mathcal P_w^0$. With $Q_w,A_w^0$ as in
\eqref{eq:images:residual-domains}, let
\begin{equation*}
X_w:=A_w^0\cup\bigcup_{R\in\mathcal P_{2,w}^{\rm sel}}V(R)
                 \cup V\left(\bigcup\operatorname{im}(\kappa_w)\right).
\end{equation*}
For each $w\in U$ there is an injection $\Psi_w:X_w\to V$ extending
$\phi_w$. For every $I\in\mathcal I_{2,w}$ and $j\in T_{w,I}$, it
maps segment $j$ of $\theta_{2,w}^{-1}(I)$ in order onto $R_{w,a_j(I)}$.
For every $W\in\mathcal P_w^0$, it maps the cycle $\kappa_w(W)$
in cyclic order onto $C_W$. Moreover,
\begin{equation}
 X_w\cap V(Q_w)=A_w^0,\qquad
 \bigcup_{I\in\mathcal I_{2,w}}(I\cup\{I^+\})\subseteq\Psi_w(X_w),
 \label{eq:images:occupied-intervals}
\end{equation}
and $\phi_w(A_w^0)\subseteq E_w^{\rm end}\cup B_w^{\rm miss}\cup\pi(B_w^{\rm miss})$.
\end{lemma}
\begin{proof}
Fix $w\in U$. For $I\in\mathcal I_{2,w}$, let $P:=\theta_{2,w}^{-1}(I)$. For
each $j\in T_{w,I}$ we map the segment from $x_{cj}(P)$ to $x_{c(j+1)}(P)$ in
order onto $R_{w,a_j(I)}$, which runs from $a_j(I)$ to $a_{j+1}(I)$. For each
$W\in\mathcal P_w^0$, we map $\kappa_w(W)$ onto $C_W$ by an isomorphism in
cyclic order, which exists as $\kappa_w$ is length-preserving. The domains of
these maps and of $\phi_w$ meet only in junctions of paths in
$\mathcal P_{2,w}$, and each such junction $x_{cj}(P)$ is sent to $a_j(I)$ by
every map whose domain contains it. Together these maps therefore define
$\Psi_w$ on $X_w$.

The junctions of the paths in $\mathcal P_{2,w}$ and the endpoints of the paths
in $\mathcal P_{1,w}$ are mapped into the sets $I\cup\{I^+\}$ with
$I\in\mathcal I_{1,w}\cup\mathcal I_{2,w}$. Distinct such vertices have
distinct images, as $\theta_{1,w},\theta_{2,w}$ are injective,
$a_0(I),\ldots,a_d(I)$ are distinct for each $I$ and these sets are pairwise
disjoint. Every other vertex of $X_w$ is mapped to an internal vertex of one of
the walks $R_{w,a_j(I)}$ or to a rim vertex of an unmarked wheel. These vertices
have unmarked spokes at $w$, so they lie in $S_w^0$ and hence avoid the sets
$I\cup\{I^+\}$, and they are all distinct, since the wheels use distinct
unmarked spokes at $w$. Thus $\Psi_w$ is injective.
No internal vertex of a path in $\mathcal P_{1,w}$ is embedded.

By the definitions of $Q_w$ and $X_w$, the vertices of $X_w$ outside
$V(Q_w)$ are precisely the interiors of the maximal selected
subpaths and the vertices of the assigned cycle components.
Thus, as $A_w^0\subseteq V(Q_w)$ by Lemma~\ref{lem:images:residual-structure}, $X_w\cap V(Q_w)=A_w^0$, proving the first equality in
\eqref{eq:images:occupied-intervals}. For each $P\in\mathcal P_{2,w}$,
every vertex $x_{cj}(P)$ is either internal to a selected subpath or
belongs to $A_w^0$. In both cases its image is $a_j(I)$, proving
the inclusion there. For $0<j<d$, the vertex $x_{cj}(P)$ remains in
$A_w^0$ precisely when $j-1\notin T(P)$ or $j\notin T(P)$. Its image belongs to $B_w^{\rm miss}$ if segment $j$ is missing,
and to $\pi(B_w^{\rm miss})$ if segment $j-1$ is missing.
For $P\in\mathcal P_{1,w}\cup\mathcal P_{2,w}$, the images of the two
endpoints $x_0(P)$ and $x_{cd}(P)$ lie in $E_w^{\rm end}$.
Together with the preceding bounds for $0<j<d$, this gives the
inclusion for $\phi_w(A_w^0)$.
\end{proof}

Consequently, for every $v\in V$,
\begin{equation}
 |\{w:v\in\phi_w(A_w^0)\}| \le |\{w:v\in E_w^{\rm end}\}|+|\{w:v\in B_w^{\rm miss}\}|+|\{w:\pi^{-1}(v)\in B_w^{\rm miss}\}|.
\label{eq:images:multiplicity}
\end{equation}

\section{Balanced orientations and exact marked indegrees}
\label{sec:family:orientations}

An \emph{oriented graph} has no loops and has at most one of the arcs
$xy,yx$ for each pair of distinct vertices.
Lemma~\ref{lem:simp:orientation-routing} balances an orientation by
reversing directed paths of length two.
Reversing a path $x\to z\to y$ lowers the outdegree of $x$ by one, raises
that of $y$ by one and changes no other outdegree.
Lemma~\ref{lem:new:marked-indegree-correction} keeps the orientation fixed
and adjusts membership in a designated arc set to realize its prescribed
indegrees, allowing changes only on a given set of arcs.
Both lemmas are applied in Section~\ref{sec:family:long-preparation}.

Lemma~\ref{lem:simp:orientation-routing} follows the switchings in the
proof of Keevash and Staden~\cite[Lemma~9.1]{KeevashStaden2022} that
exchange two edges $xz$ and $yz$ at a middle vertex $z$ between two parts of
a decomposition, with a cap on the use of each middle vertex. Our switchings
reverse directed paths $x\to z\to y$ within one orientation and use only
edges of a given set, and the many choices of
$z$ come from a hypothesis on directed paths of length two, where Keevash
and Staden use typicality.

\begin{lemma}
\label{lem:simp:orientation-routing}
Let $n,L$ be positive integers, and let $a\ge0$ and $\beta>0$.

Let $G$ be a simple graph on $V$, $|V|=n$, in which every
vertex has even degree. Let $D_0$ be an orientation of $G$
satisfying $d_{D_0}^+(v)=d_G(v)/2\pm a$ for every $v\in V$.
Let $E_{\rm el}\subseteq E(G)$.

Suppose that, for all distinct $x,y\in V$,
\begin{equation*}
 |\{z:x\to z\to y\text{ in }D_0,\ xz,zy\in E_{\rm el}\}|
 \ge\beta n,
\end{equation*}
and
\begin{equation}
 \beta n>na/L+2a+4L.
 \label{eq:simp:orientation-routing}
\end{equation}

Then there is a balanced orientation $D$ of $G$, with
$d_D^+(v)=d_D^-(v)=d_G(v)/2$ for every $v\in V$.
The graph $J$ of edges on which $D,D_0$
differ satisfies $E(J)\subseteq E_{\rm el}$ and $\Delta(J)\le a+2L$. \end{lemma}
\begin{proof}
Let $D'$ denote the current orientation, initially $D_0$.
The integer discrepancies $d_{D'}^+(v)-d_G(v)/2$ sum to zero.
If $d_{D'}^+(x)>d_G(x)/2$ and $d_{D'}^+(y)<d_G(y)/2$, we reverse a directed
path $x\to z\to y$ whose edges belong to $E_{\rm el}$
and have not previously been reversed. This reduces the total
positive discrepancy by one and leaves the discrepancy at $z$ unchanged. At most $na$ steps are needed. A vertex is chosen as $x$ only while its
discrepancy is positive and as $y$ only while it is negative, and each such
choice moves its discrepancy by one towards zero. So each vertex $v$ is an
endpoint at most $|d_{D_0}^+(v)-d_G(v)/2|\le a$ times. We exclude a vertex as a middle vertex once it has been used $L$ times in that
role. Of the at least $\beta n$ choices for $z$ with $x\to z\to y$ in $D_0$ and both edges
in $E_{\rm el}$, at most $na/L$ have reached this limit. Previously reversed edges
incident with $x$ or $y$ exclude at most $2a+4L$ more choices. By \eqref{eq:simp:orientation-routing}, some $z$ remains for which both arcs
still have their original directions in $D'$. The procedure ends with every discrepancy
zero, and each vertex meets at most $a+2L$ reversed edges.
\end{proof}

\begin{lemma}
\label{lem:new:marked-indegree-correction}
Let $n\ge1$ be an integer, let $\rho>0$, and let
$0<\eta\le\rho$.
Let $P$ be an oriented graph on $n$ vertices, let
$M_0\subseteq E(P)$, let $A\subseteq E(P)$, and let
$f:V(P)\to\mathbb Z_{\ge0}$. Suppose that, for every $v\in V(P)$,
\begin{equation*}
 d_{M_0}^-(v)=f(v)\pm \eta n,\qquad
 d_{A\cap M_0}^-(v)\ge\rho n,\qquad
 d_{A\setminus M_0}^-(v)\ge\rho n.
\end{equation*}
Then there is $M\subseteq E(P)$ such that $d_M^-(v)=f(v)$ for all $v\in V(P)$ and $M\triangle M_0\subseteq A$. Let
$J:=(V(P),\{\{u,v\}:u\to v\in M\triangle M_0\})$. Then
\begin{equation}
 \Delta(J)\le(1+2/\rho)\eta n+1.
 \label{eq:new:orientation-and-types:O2}
\end{equation}
\end{lemma}
The proof is given in Appendix~\ref{app:proof:lem-new-marked-indegree-correction}.

\section{Embedding a small remainder with prescribed vertex images}
\label{sec:family:embedding}

All paths and cycles in this section are directed.
Lemma~\ref{lem:new:prescribed-embedding} extends prescribed vertex images to
embeddings of small unions $Q_w$, $w\in W$, of directed paths, isolated
vertices and cycles, choosing the other images in given sets $L_w$ and the
new arcs in a given oriented graph $D$. Neighborhood conditions on these
sets (Definition~\ref{def:lists:extending}) ensure that the embeddings can
be completed, while bounds on the number of prescribed and newly chosen
images control the total edge use at each vertex.
When a vertex of $Q_w$ is embedded and the previous vertex on its path or
cycle is already embedded, with image $x$, its image is chosen in
$N_D^+(x)\cap L_w$. If the next vertex is already embedded, with image $y$,
the choice is in $N_D^-(y)\cap L_w$. When both are already embedded, they are
distinct, as $Q_w$ has no cycle of length two, and so have distinct images.
The last condition of Definition~\ref{def:lists:extending} bounds the
intersection of the two sets from below before previously used vertices and
edges are excluded.
Lemma~\ref{lem:lists:deletion-bound} bounds the loss in these conditions
when a few vertices leave a set and each vertex loses a few in- and
out-neighbors.
Lemma~\ref{lem:new:prescribed-edge-assignment} assigns the edges of a graph
to indices so that each index receives a matching of bounded size, and
Lemma~\ref{lem:new:prescribed-positions} prescribes the ends of a given
oriented matching and the vertices of a given set as images of further
vertices of a graph $Q$, so that the arcs of $Q$ between prescribed vertices
are mapped onto the matching. Lemma~\ref{lem:list:raw} shows that the sets
obtained from a raw interval sample are, with high probability, $\lambda$-extending
for a constant $\lambda>0$ in the random oriented graph $D_0$ defined before that lemma.
Sections~\ref{sec:family:ordinary-preparation}
and~\ref{sec:family:long-preparation} apply
Lemmas~\ref{lem:list:raw}, \ref{lem:new:prescribed-edge-assignment},
\ref{lem:lists:deletion-bound}, \ref{lem:new:prescribed-positions}
and~\ref{lem:new:prescribed-embedding} in this order.

\begin{definition}[Extending lists]\label{gls:extending-lists}
\label{def:lists:extending}
Let $D$ be an oriented graph on $V$, $|V|=n$, and let $\lambda\ge0$.
A set $L\subseteq V$ is \emph{$\lambda$-extending in $D$} if $|L| \geq \lambda n$ and
\begin{align*}
 |N_D^+(x)\cap L|,\ |N_D^-(x)\cap L|\ge\lambda n \quad(x\in V),\qquad |N_D^+(x)\cap N_D^-(y)\cap L|\ge\lambda n \quad(x\ne y\in V).
\end{align*}
\end{definition}

\begin{lemma}
\label{lem:lists:deletion-bound}
Let $n\ge1$ and $\beta,z,t\ge0$. Let $D_0,D_1$ be oriented graphs
on the same $n$-vertex set $V$, and let $O,L\subseteq V$.
Suppose that $O$ is $\beta$-extending in
$D_0$, $|O\setminus L|\le z$, and
$|N_{D_0}^{\sigma}(v)\setminus N_{D_1}^{\sigma}(v)|\le t$
for every $v\in V$ and $\sigma\in\{+,-\}$.
Let $\beta':=\beta-(z+2t)/n$. If $\beta'\ge0$, then $L$ is
$\beta'$-extending in $D_1$.
\end{lemma}
\begin{proof}
For distinct $x,y\in V$, we have $|L\cap N_{D_1}^+(x)\cap N_{D_1}^-(y)| \ge |O\cap N_{D_0}^+(x)\cap N_{D_0}^-(y)|-z-2t \ge\beta n-z-2t$.
The sets $L\cap N_{D_1}^{+}(x)$ and $L\cap N_{D_1}^{-}(x)$ each
have size at least $\beta n-z-t$, and $|L|\ge\beta n-z$.
Thus $L$ is $\beta'$-extending.
\end{proof}

\begin{lemma}
\label{lem:new:prescribed-embedding}
Let $0<\beta\le1$, $0<\delta\le(\beta/100)^2$ and
$n\ge2/\sqrt\delta$.
Let $D\subseteq D^*$ be oriented graphs on a set $V$ of size $n$,
and let $W$ be a set with $|W|\le n$.
For each $w\in W$, let $L_w\subseteq V$ be $\beta$-extending in $D$.
For each $w\in W$, let $Q_w$ be a vertex-disjoint union of directed
paths, isolated vertices and directed cycles of length at least three,
with $|V(Q_w)|\le\delta n$. Let $A_w\subseteq V(Q_w)$ and let
$\phi_w:A_w\to V$ be an embedding of $Q_w[A_w]$ in $D^*$.
Let $E_w^0:=E(\phi_w(Q_w[A_w]))$ and assume
\begin{equation*}
    E_{\rm phys}((V,E_w^0))\cap E_{\rm phys}((V,E_{w'}^0))=\varnothing\quad(w\ne w'\in W),\qquad |\{w\in W:v\in\phi_w(A_w)\}|\le\delta n\quad(v\in V).
\end{equation*}

Let $J$ be a graph on $V$ with $\Delta(J)\le\delta n$, where the set $E(J)$ and the sets $E_{\rm phys}((V,E_w^0))$ are not necessarily disjoint.
Then there exist embeddings $\Phi_w:Q_w\to D^*$, $w\in W$,
with the following properties. Writing
$E_w:=E(\Phi_w(Q_w))$ and $F:=(V,\bigcup_{w\in W}E_{\rm phys}((V,E_w)))$, we have
\begin{enumerate}[label=\textup{(\roman*)}]
    \item For every $w\in W$,
    \begin{equation*}
        \Phi_w|_{A_w}=\phi_w,\qquad
        \Phi_w(V(Q_w)\setminus A_w)\subseteq L_w,\qquad
        E_w\setminus E_w^0\subseteq E(D).
    \end{equation*}
    \item The sets $E_{\rm phys}((V,E_w))$, $w\in W$, are pairwise disjoint,
    and $E_{\rm phys}((V,E_w\setminus E_w^0))\cap E(J)=\varnothing$
    for each $w\in W$.
    \item The graph $F$ has maximum degree at most $5\sqrt\delta\,n$,
    and the number of free vertices mapped to any given $v$, summed over
    the embeddings, satisfies
    \begin{equation*}
        |\{(w,x):w\in W,\ x\in V(Q_w)\setminus A_w,\ \Phi_w(x)=v\}| \le\sqrt\delta\,n+1\quad(v\in V).
    \end{equation*}
\end{enumerate}
\end{lemma}

\begin{proof}
The proof follows the greedy embedding of Keevash and
Staden~\cite[Section~9.2]{KeevashStaden2022}. As there, the free images are
chosen one at a time in a set given for each index, joined by arcs to the
images of embedded neighbors, avoiding vertices that already lie in too many of the
embeddings, and a lower bound on common neighborhoods within these sets,
here the hypothesis that each $L_w$ is $\beta$-extending, gives a choice.
Keevash and Staden prescribe the images of the ends of paths. Here the
prescribed set $A_w$ is arbitrary, the arcs of $Q_w[A_w]$ are prescribed as
well, in $D^*$ but not necessarily in $D$, and all prescribed edges are
reserved before any free image is chosen. Moreover, the avoidance of vertices that lie in too many embeddings counts only the images of free vertices, the prescribed images at a vertex
are bounded by a hypothesis instead, and every new edge avoids $J$.

Set $t:=\sqrt\delta\,n$. The hypotheses give $t\ge2$ and
$\delta n\le t\le\beta n/100$. At each stage, let $f(v)$ be the number of
already embedded vertices in the sets $V(Q_w)\setminus A_w$, summed over
$w\in W$, whose image is $v$. We never choose $v$ as a new free image while
$f(v)\ge t$, so $f(v)<t+1$ at every stage. As at most
$|W|\delta n\le\delta n^2$ free vertices are embedded in total, at most
$\delta n^2/t=t$ vertices have $f(v)\ge t$ at any stage.

Let $F_{\rm used}$ be the graph on $V$ whose edges are all prescribed
physical edges, including those of indices not yet processed, and all new
physical edges already embedded. A vertex $v$ is a prescribed image for at
most $\delta n$ indices and a free image fewer than $t+1$ times, each time of
a single vertex of $Q_w$, which has degree at most two. Hence
$\Delta(F_{\rm used})\le2\delta n+2t+2$ and
$\Delta(J\cup F_{\rm used})\le3\delta n+2t+2\le8t$.

We process the indices one at a time and, for each $w$, embed the vertices
of $V(Q_w)\setminus A_w$ one at a time, in any order. The vertices of $A_w$
count as embedded from the start, with images given by $\phi_w$.
Let $u$ be the vertex to be embedded. We choose its image $z\in L_w$ with
$z\in N_D^+(x)$ if the previous vertex of $u$ is embedded, with image $x$,
and $z\in N_D^-(y)$ if the next vertex of $u$ is embedded, with image $y$.
As $L_w$ is $\beta$-extending in $D$, at least $\beta n$ vertices of $L_w$
satisfy these conditions, by the last condition of
Definition~\ref{def:lists:extending} when both neighbors are embedded, as
then the previous and next vertex of $u$ are distinct, since $Q_w$ has no
cycle of length two, and so $x\ne y$ by injectivity. Among them we exclude the at most $t$ vertices
$v$ with $f(v)\ge t$, the at most $\delta n$ vertices that are already images
of vertices of $Q_w$, and, for each of $x,y$ that is defined, the at most
$8t$ vertices joined to it in $J\cup F_{\rm used}$. Since
$\beta n-t-\delta n-16t>0$ by the bounds on $t$, a choice remains, and the
new physical edges at $z$ avoid $J\cup F_{\rm used}$. The arcs of
$Q_w[A_w]$ have their images under $\phi_w$, which completes the embedding
of $Q_w$.

At the end, $F=F_{\rm used}$, so
$\Delta(F)\le2\delta n+2t+2\le5\sqrt\delta\,n$, and every $f(v)$ is less than
$\sqrt\delta\,n+1$. Together with the choices above and the disjointness of
the prescribed physical edges, this gives (i)--(iii).
\end{proof}

For an oriented matching $M$, we write $\partial M$ for its endpoint
set.

\begin{lemma}
\label{lem:new:prescribed-positions}
Let $Q$ be a finite directed graph whose components are directed
paths, isolated vertices, and directed cycles of length at least three.
Let $A_0\subseteq V(Q)$ be independent. Let $X$ be a finite set
and let $\psi:A_0\to X$ be injective.
Let $M$ be an oriented matching on $X$ and let $Z\subseteq X$.
Assume that $\psi(A_0)$, $\partial M$ and $Z$ are pairwise disjoint
and that $e(Q)\ge|V(Q)|-|A_0|$. If
\begin{equation}
 |V(Q)|\ge8|A_0|+8e(M)+4|Z|+10,
 \label{eq:new:late:S6}
\end{equation}
then there are $A_0\subseteq A\subseteq V(Q)$ and an injection
$\psi':A\to X$ extending $\psi$ such that $\psi'(A)=\psi(A_0)\mathbin{\dot\cup}\partial M \mathbin{\dot\cup}Z$ and $E(\psi'(Q[A]))=E(M)$.
Here, the edge image is the oriented arc set $\{\psi'(x)\to\psi'(y):x\to y\in E(Q[A])\}$.
\end{lemma}
\begin{proof}
Set $a_0:=|A_0|$, $m:=e(M)$ and $z:=|Z|$.
Closed neighborhoods are taken in the underlying undirected graph of $Q$.
As this graph has maximum degree at most two, the closed neighborhood of a
vertex meets at most four edges. We delete the closed neighborhoods of the
vertices of $A_0$, then choose $m$ edges and then $z$ further vertices
successively, deleting after each choice the closed neighborhoods of the
endpoints of the chosen edge or of the chosen vertex. These deletions meet
at most $4a_0+8m+4z$ edges, whereas $e(Q)\ge|V(Q)|-a_0>4a_0+8m+4z$ by the
hypothesis on $e(Q)$ and \eqref{eq:new:late:S6}. Hence an edge with no deleted endpoint remains
before each choice, and each further vertex can be chosen as an endpoint of
such an edge.
The selected edges form an induced matching. None of their endpoints lies in $A_0$, has a
neighbor in $A_0$, or is adjacent to any of the $z$ additional vertices.
The $z$ additional vertices are mutually nonadjacent and avoid $A_0$ and
its neighbors. As $A_0$ is independent, the only arcs induced by the union
of $A_0$, the endpoints of the selected edges and the additional vertices
are the selected matching edges.
We map the selected edges bijectively onto $M$, respecting their
orientations, and the additional vertices bijectively onto $Z$.
The image sets are disjoint, so these maps together with $\psi$
give the required injection.
\end{proof}

\begin{lemma}\label{lem:new:prescribed-edge-assignment}
Let $n\ge1$ be an integer, let $a>0$ and $0\le b\le a/16$.
Let $M$ be a simple graph on $V$, $|V|=n$, and let $W$ be a set.
For each edge $e\in E(M)$, let $\mathcal L(e)\subseteq W$
have size at least $an$.
For each vertex $v$, let $\mathcal B(v)\subseteq W$ be a set
of forbidden indices, of size at most $bn$.
Assume $\Delta(M)\le bn$.
Then there is an assignment $f:E(M)\to W$ such that
\begin{enumerate}[label=\textup{(\roman*)}]
    \item $f(uv)\in\mathcal L(uv)\setminus (\mathcal B(u)\cup\mathcal B(v))$.
    \item $f^{-1}(w)$ is a matching for every $w\in W$.
    \item $|f^{-1}(w)|\le\lceil4|E(M)|/(an)\rceil$ for every $w\in W$.
\end{enumerate}
\end{lemma}

\begin{proof}
If $E(M)=\varnothing$, take the empty assignment. Hence assume
$E(M)\ne\varnothing$, and set $\nu:=\lceil4|E(M)|/(an)\rceil$, so $\nu\ge1$.

Assign the edges successively. For $uv$, at most $2bn$ indices belong to $\mathcal
B(u)\cup\mathcal B(v)$, at most $2bn$ have been used at $u$ or $v$, and at most
$|E(M)|/\nu\le an/4$ have already been assigned $\nu$ edges. Together these exclude at most
$4bn+an/4\le an/2<|\mathcal L(uv)|$ indices, so the assignment can continue.
\end{proof}

\paragraph{Neighborhood lists in a raw interval sample.}
Let $G$ be a graph on $V$, let $W$ be disjoint from $V$, let
$X\subseteq V$, and let $d\ge2$ be an integer. Let $\pi$ be a permutation
of $V$ whose cycles all have length greater than $10d$.
Let $q:W\to[0,1/8]$, $s:W\to[0,1]$
and $p\in[0,1/2]$ with $s(w)\le1-(1+1/d)q(w)$.
Let $(\mathcal X_w^g)_{w\in W,g\in\{1,2\}}$ and $(B_{w,x})$ be
a raw interval sample with $\Gamma=\{1,2\}$, $\Sigma=\{0\}$,
$q_1=0$, $q_2=q$ and $s_0=s$, as in
Definition~\ref{def:four:local-interval-law}.
Independently of this sample, let $(C_e)_{e\in E(G)}$ be independent
random variables with
\begin{equation*}
 \Pr(C_{\{x,y\}}=(x,y))=\Pr(C_{\{x,y\}}=(y,x))=p,
 \qquad \Pr(C_{\{x,y\}}=\bot)=1-2p.
\end{equation*}
We define the oriented graph $D_0$ by
$E(D_0):=\{x\to y:xy\in E(G),\ C_{xy}=(x,y),\ \operatorname{dist}_\pi(x,y)>3d\}$. Let $H_0$ have edge set
$E(H_0):=\{xw:B_{w,x}=0,\ x\notin \bigcup_{I\in\mathcal X_w^2}(I\cup\{I^+\})\}$, and let
$L_w^0:=N_{H_0}(w)\setminus X$.

\Needspace{8\baselineskip}
\begin{lemma}
\label{lem:list:raw}
Let $0<\alpha_{\rm list}<1/2$, $0<p_{\rm list}\le1/2$ and
$0<s_{\rm list}\le1$, and let $\beta_{\rm list}:=\alpha_{\rm list}p_{\rm list}^2s_{\rm list}/16$. For every
integer $d\ge2$ there is $n_0\in\mathbb N$, depending only on
these parameters, such
that the following holds for $n\ge n_0$.
Let $G$ be a graph on $V$ with $|V|=n$ and $\delta(G)\ge(1/2+\alpha_{\rm list})n$.
Let $W$ be disjoint from $V$ with $|W|\le n$, and let $X\subseteq V$ have size
at most $\alpha_{\rm list}n/2$. Let $\pi$ be a permutation of $V$ with $L_\pi>10d$.
Let $q:W\to[0,1/8]$, $s:W\to[s_{\rm list},1]$ and
$p\in[p_{\rm list},1/2]$ with $s(w)\le1-(1+1/d)q(w)$.

For $D_0,H_0$ sampled as above, with probability at least $1-n^{-20}$,
\begin{equation}
 L_w^0\text{ is }12\beta_{\rm list}\text{-extending in }D_0
 \quad\text{for every }w\in W.
 \label{eq:list:raw-bounds}
\end{equation}
If $|W|\ge\kappa n$ for a fixed $\kappa>0$, we may choose $n_0$ also
in terms of $\kappa$ so that, with probability at least $1-n^{-20}$,
\eqref{eq:list:raw-bounds} holds and
\begin{equation}
 |N_{H_0}(x)\cap N_{H_0}(y)|\ge\tfrac12e^{-3}s_{\rm list}^2|W|
 \quad(x\ne y\in V).
 \label{eq:list:common-indices}
\end{equation}
\end{lemma}
\begin{proof}
We may assume $n\ge2$. For distinct $x,y\in V$, let $P_{x,y}$ be the set of
$z\in N_G(x)\cap N_G(y)\setminus X$ with $\operatorname{dist}_\pi(x,z)>3d$ and
$\operatorname{dist}_\pi(z,y)>3d$, and for $w\in W$ let $N_{w,x,y}$ be the set
of $z\in P_{x,y}$ with $\sigma_{\mathcal X}(zw)=0$, $C_{xz}=(x,z)$ and
$C_{zy}=(z,y)$. By~\eqref{eq:interval:assignment}, $\sigma_{\mathcal X}(zw)=0$
means that $z$ lies in no sampled extended interval at $w$ and $B_{w,z}=0$, so
$zw\in E(H_0)$. Hence
$N_{w,x,y}\subseteq L_w^0\cap N_{D_0}^+(x)\cap N_{D_0}^-(y)$. As $n\ge2$, each
of the sets in Definition~\ref{def:lists:extending} for $L_w^0$ contains
$N_{w,x,y}$ for some distinct $x,y$, so~\eqref{eq:list:raw-bounds} follows
once $|N_{w,x,y}|\ge12\beta_{\rm list}n$ for all $w\in W$ and all distinct
$x,y\in V$.

Fix $w,x,y$. As $\delta(G)\ge(1/2+\alpha_{\rm list})n$, we have
$|N_G(x)\cap N_G(y)|\ge2\alpha_{\rm list}n$, and at most $12d+2$ vertices are
at $\pi$-distance at most $3d$ from $x$ or $y$. So
$|P_{x,y}|\ge2\alpha_{\rm list}n-|X|-(12d+2)\ge\alpha_{\rm list}n$ for large
$n$. For $z\in P_{x,y}$, the edges $xz$ and $zy$ are distinct, and their states
are independent of each other and of the raw interval sample. As
$\Pr(\sigma_{\mathcal X}(zw)=0)=s(w)$ by Lemma~\ref{lem:interval:raw-law}, we
get $\mathbb E|N_{w,x,y}|=p^2s(w)|P_{x,y}|\ge16\beta_{\rm list}n$. The set
$N_{w,x,y}$ is determined by the independent vectors
$\xi_{w,a}=(A_{w,a},G_{w,a},B_{w,a})$, $a\in V$, and the states of the at most
$2n$ edges of $G$ at $x$ or $y$. By Lemma~\ref{lem:interval:raw-law}, changing
one $\xi_{w,a}$ changes $\sigma_{\mathcal X}(zw)$ only for the at most $3d+1$
vertices $z=\pi^k(a)$ with $-d\le k\le2d$, and changing the state of one edge
changes the membership of at most one $z$. So the squared bounded-difference
constants sum to at most $((3d+1)^2+2)n$. McDiarmid's bounded-differences
inequality (Theorem~\ref{thm:prelim:bounded-differences}) with deviation
$4\beta_{\rm list}n$ and a union bound over the at most $n^3$ triples
$(w,x,y)$ bound the failure probability of~\eqref{eq:list:raw-bounds} by
$2n^3\exp\bigl(-32\beta_{\rm list}^2n/((3d+1)^2+2)\bigr)$, which is at most
$n^{-20}$ for sufficiently large $n$ in terms of $\alpha_{\rm list}$,
$p_{\rm list}$, $s_{\rm list}$ and $d$.

For~\eqref{eq:list:common-indices}, let $|W|\ge\kappa n$, and fix distinct
$x,y\in V$ and $w\in W$. As $q_1=0$, Lemma~\ref{lem:interval:raw-law} shows
that $x$ lies in a sampled extended interval at $w$ with probability
$1-\overline q(w)=(1+1/d)q(w)\le3/16$, and the same holds for $y$. So neither
of them does with probability at least $5/8$. This event
is determined by the activation and start-color variables, and $B_{w,x}$ and
$B_{w,y}$ are independent of each other and of these variables, each being $0$
with probability $s(w)/\overline q(w)\ge s_{\rm list}$. Hence
$\sigma_{\mathcal X}(xw)=\sigma_{\mathcal X}(yw)=0$, which gives
$xw,yw\in E(H_0)$, with probability at least $5s_{\rm list}^2/8$, and these
events are independent over $w\in W$ by Lemma~\ref{lem:interval:raw-law}. The
lower-tail Chernoff bound (Lemma~\ref{lem:prelim:chernoff}), applied to the
number of these events with $1/2$ playing the role of $\varepsilon$, gives
$|N_{H_0}(x)\cap N_{H_0}(y)|\ge5s_{\rm list}^2|W|/16\ge\tfrac12e^{-3}s_{\rm list}^2|W|$
except with probability at most $\exp(-5s_{\rm list}^2|W|/64)$. The sum of
these bounds over the at most $n^2$ pairs $x,y$ and the first failure bound is
at most $n^{-20}$ for sufficiently large $n$ in terms of $\kappa$ and the
preceding fixed parameters.
\end{proof}

\section{Ordinary preparation}\label{sec:family:ordinary-preparation}
This section proves Proposition~\ref{prop:family:ordinary-preparation}.
Section~\ref{subsec:preparation:shared-candidates} sets up the candidate
wheels and wheel hypergraphs, the estimates for their weighted sums and a
rounding lemma, for use here and in
Section~\ref{sec:family:long-preparation}. Each preparation fixes its own
candidates, and the items that concern only the ordinary preparation say so.
As in Keevash and Staden~\cite[Sections~6 and~7]{KeevashStaden2022}, the
approximate packing is a matching in a hypergraph whose hyperedges are wheels,
with weights normalized at each hub. Unlike there, the weights need not be
equal for all wheels of one kind at a hub, as they are built from rim weights
given by fractional cycle decompositions (Theorem~\ref{thm:four:dense-spread})
for unmarked rims and by Theorem~\ref{thm:four:successor-kernel} for marked
rims.

\subsection{Candidate wheels and wheel hypergraphs for both preparations}
\label{subsec:preparation:shared-candidates}
Let $P$ be a graph on $V$, let $U$ be disjoint from $V$, and let $\pi$ be a
permutation of $V$. We use the candidate indices of
Section~\ref{sec:four:subgraph-estimates}, and call $i=(0,w,r,\mathbf x)$ an
\emph{unmarked candidate} and $i=(K,w,c,\mathbf x)$ a \emph{marked candidate},
in both cases with \emph{hub} $w$. Let $q_i$, $E_V$, $E_{VU}$, $e_{i,h}$,
$\vec e_{i,h}$, $t_{i,h}$, $E_V(i)$, $E_U(i)$ and $\iota(i)$ be as there (see
\eqref{eq:mixed:ordered-physical-map}--\eqref{eq:mixed:physical-incidence}),
with $\mathbf x=(x_0,\ldots,x_{q_i-1})$ and $x_{q_i}:=x_0$. As there, the physical rim edges $e_{i,h}$, $0\le h<q_i$,
of a candidate are distinct members of $E(P)$. We call $h=q_i-1$ the
\emph{closing position}. At position $h$, the candidate has the auxiliary arc
$(x_h\to x_{h+1},t_{i,h})$, whose physical image is $e_{i,h}$
(Definition~\ref{gls:physical-image}). Let $E:=E_V\mathbin{\dot\cup} E_{VU}$,
identifying $V\times U$ with $E_{VU}$, and let $\mathcal I$ be a set of
candidate indices.
In an unmarked candidate all auxiliary arcs and spokes have type $0$.
In a marked candidate only the auxiliary arc $(x_{c-1}\to x_0,K)$ and the
spoke $x_0w$ have type $K$. These types belong to the candidate. In the
ordinary preparation, they give no permanent type to a physical rim edge
shared by different candidates.
For\phantomsection\label{gls:physical-edge-sets-of-candidate-wheel-families} a family $\mathcal P$ of candidate wheels, let $E_V(\mathcal P)$ and
$E_U(\mathcal P)$ be the unions of $E_V(i)$ and of $E_U(i)$, respectively, over the
candidates $i$ of $\mathcal P$. Thus $E_V(\mathcal P)$ is the set of physical rim edges
and $E_U(\mathcal P)$ the set of spokes of the wheels in $\mathcal P$.

We will restrict the rim tuples to $(3d,\pi)$-separated tuples
(Definition~\ref{def:new:permutation-intervals}), for a fixed integer $d\ge1$.
For such a tuple, the edges $e_{i,h}$, $0\le h<q_i$, are distinct. In the
unmarked case they are the edges of a cycle through the $r\ge3$ distinct
entries. In the marked case, $e_{i,0},\ldots,e_{i,c-2}$ form a path through
the $c$ distinct entries, and $e_{i,c-1}=\{x_{c-1},\pi(x_0)\}$ is not one of
them, since $\operatorname{dist}_\pi(x_0,\pi(x_0))\le1\le3d$ gives
$\pi(x_0)\notin\{x_1,\ldots,x_{c-1}\}$, and if $\pi(x_0)=x_0$, then
$e_{i,c-1}=\{x_{c-1},x_0\}$ is not on the path as $c\ge3$.
In the ordinary preparation we also require the endpoints of each
physical rim edge to be at $\pi$-distance greater than $3d+2$.
Write $n:=|V|$. Fix a rim edge at one position of a tuple of length $q$, with endpoints
$x,y$ in traversal order. This fixes two entries, namely $x,y$ except
at the marked closing position, where it fixes $x,\pi^{-1}(y)$.
Suppose these fixed entries satisfy all distance conditions involving
only them. Any violated distance condition therefore involves at least
one free entry. Once the entry at the other position is fixed, at most
$O(d)$ values of the free entry violate that condition, including when
one endpoint is shifted by $\pi$.
Summing over pairs of positions excludes $O_{q,d}(n^{q-3})$ tuples.
When only the entry at one position is prescribed, the same count gives
$O_{q,d}(n^{q-2})$.
Thus for rim tuples of individual weight $O(n^{2-q})$, the lost weight at a
prescribed position is $O(1/n)$ for each such edge and $O(1)$ for each vertex.

\paragraph{Indexed wheel hypergraphs and their weights.}
For each $e\in E$, let $\Sigma_e$ be its finite set of possible sampling states.
For\phantomsection\label{gls:indexed-wheel-hypergraph-for-preparation} each candidate $i\in\mathcal I$, let
$s_i\in\prod_{e\in\iota(i)}\Sigma_e$ be the fixed vector specifying the state $s_i(e)$ that $i$
requires at each $e\in\iota(i)$. For each $e\in E$, let $\Sigma_e^{\rm app}\subseteq\Sigma_e$
contain $s_i(e)$ for every $i$ with $e\in\iota(i)$.
For an assignment $\sigma$, we define an indexed hypergraph by
\begin{equation}
V(\mathcal H(\sigma)):=\{e\in E:\sigma(e)\in\Sigma_e^{\rm app}\},\qquad E(\mathcal H(\sigma)):=\{i\in\mathcal
I:\sigma|_{\iota(i)}=s_i\},\qquad \iota_{\mathcal H(\sigma)}(i):=\iota(i).
\label{eq:preparation:incidence-hypergraph}
\end{equation}
We\phantomsection\label{gls:indexed-wheel-hypergraph-for-preparation:realized} call $i\in\mathcal I$ \emph{realized} if $\sigma|_{\iota(i)}=s_i$, that is,
if $i\in E(\mathcal H(\sigma))$.
Each physical rim edge or spoke $e\in E$ with
$\sigma(e)\in\Sigma_e^{\rm app}$ gives one vertex of $\mathcal H(\sigma)$,
even if no realized candidate contains it. Consequently, a matching in
$\mathcal H(\sigma)$ selects candidate wheels that use no physical rim
edge or spoke twice. Two distinct indices in $E(\mathcal H(\sigma))$ give parallel hyperedges when their incidence sets agree. Let
$J_i(f):=\mathbf1_{\{\sigma(f)=s_i(f)\}}$.

Let\phantomsection\label{gls:indexed-wheel-hypergraph-for-preparation:deleted}\label{gls:preparation-potential-loads-and-hub-totals} $\Omega:\mathcal I\to\mathbb R_{\ge0}$. For $F\subseteq P$, let
$\mathcal H_F$ be obtained from $\mathcal H(\sigma)$ by deleting the
vertices $E(F)\cap V(\mathcal H(\sigma))$ and their incident hyperedges,
and let $\Omega_F:=\Omega|_{E(\mathcal H_F)}$. No other vertex is deleted, so
$V(\mathcal H_F)=V(\mathcal H(\sigma))\setminus E(F)$. For $a\in\Sigma_e^{\rm app}$ let
$\mathcal I(e,a):=\{i\in\mathcal I:e\in\iota(i),\ s_i(e)=a\}$. We define
\begin{equation}
 Z^F_{e,a}:=
 \sum_{\substack{i\in\mathcal I(e,a)\\
       (E_V(i)\setminus\{e\})\cap E(F)=\varnothing}}
       \Omega(i)\prod_{f\in\iota(i)\setminus\{e\}}J_i(f).
 \label{eq:preparation:wheel-deletion}
\end{equation}
The sum includes each $i\in\mathcal I(e,a)$ whose rim edges other than $e$ avoid $E(F)$. Such a candidate contributes $\Omega(i)$ if $\sigma(f)=s_i(f)$ for every $f\in\iota(i)\setminus\{e\}$, and zero otherwise. The product omits $J_i(e)=\ind_{\{\sigma(e)=a\}}$ whether $e$ is a rim edge or a spoke. Thus $Z^F_{e,a}$ is defined even when $\sigma(e)\ne a$ or when a rim root $e$ belongs to $E(F)$. We call the sums $Z^F_{e,a}$ \emph{potential loads}. If $\sigma(e)=a$ and
$e\notin E(F)$, it follows that
$Z^F_{e,a}=d_{\Omega_F}^{\mathcal H_F}(e)$.
Let\phantomsection\label{gls:preparation-potential-loads-and-hub-totals:hub-totals} $\mathcal I^0_{r,w}$ be the unmarked $r$-wheel candidates at hub $w$.
The total weight of those realized candidates whose rim edges avoid $E(F)$ is
\begingroup\displaywidowpenalty=10000
\begin{equation}
 T^F_{r,w}:=
 \sum_{\substack{i\in\mathcal I^0_{r,w}\\E_V(i)\cap E(F)=\varnothing}}
       \Omega(i)\prod_{f\in\iota(i)}J_i(f).
\end{equation}\endgroup
We write
\begin{equation}
 Z_{e,a}:=Z^{\varnothing}_{e,a},\qquad T_{r,w}:=T^{\varnothing}_{r,w}.
 \label{eq:preparation:wheel-potential}
\end{equation}

\paragraph{Concentration of weighted wheel sums.}
Suppose $n=|V|\ge1$, $|U|\le n$, and the lengths lie in a fixed
finite set $\mathcal L$. Let $d\ge2$ be an integer.
Let $\sigma$ be a random assignment of a state $\sigma(e)$ to each physical
rim edge $e\in E(P)$ and of a state $\sigma(vw)$ to each $vw\in V\times U$.
The rim states $\sigma(e)$, $e\in E(P)$, are mutually
independent, and $\Sigma_e^{\rm app}$ has at most four elements for each
$e\in E(P)$. There is a raw interval sample $\mathcal X$
(Definition~\ref{def:four:local-interval-law}, with $U$ playing the role of $W$),
whose activation, start-color and label-color variables are independent of the
rim states, such that $\sigma(vw)=\sigma_{\mathcal X}(vw)$ for every
$vw\in V\times U$, with $\sigma_{\mathcal X}$ as in~\eqref{eq:interval:assignment}.
Moreover, $\Sigma_{vw}^{\rm app}\subseteq\{\mathrm o_2,2\}$ for every
$vw\in V\times U$. The sampling experiments of
Sections~\ref{step:ordinary:sample} and~\ref{step:long:sample} are of this
form.
The candidate set $\mathcal I$, the required-state functions $s_i$
and the coefficients $\Omega(i)$ are fixed before sampling. Assume
\begin{equation}
 0\le\Omega(i)\le A_{q_i}n^{1-q_i}\qquad(i\in\mathcal I).
 \label{eq:preparation:shared-coefficient-bound}
\end{equation}
For every $\eta_{\rm app}>0$, there are constants $C_d,c_d>0$,
depending only on $\mathcal L$, $(A_q)_{q\in\mathcal L}$, $d$ and
$\eta_{\rm app}$, such that, with failure probability at most
$C_dn^2\exp(-c_dn)$,
\begin{equation}
 Z_{e,a}=\mathbb EZ_{e,a}\pm \eta_{\rm app}/2,
 \qquad T_{r,w}=\mathbb ET_{r,w}\pm \eta_{\rm app}n/2
\label{eq:preparation:raw-concentration}
\end{equation}
simultaneously for every $e\in E$, $a\in\Sigma_e^{\rm app}$,
$r\in\mathcal L$ and $w\in U$.

\begin{proof}[Proof of \eqref{eq:preparation:raw-concentration}]
Let $K_{\rm cd}$ be the constant of Lemma~\ref{lem:pr:wheel-codegrees} for
$\mathcal L$ and $(A_q)_{q\in\mathcal L}$. Set $B_d:=2(3d+1)$,
$C_d:=8+2|\mathcal L|$,
$C:=\max\{1,K_{\rm cd},8\sum_{q\in\mathcal L}q^2\max\{A_q,0\}\}$ and
$c_d:=\eta_{\rm app}^2/(2C^2B_d^2)$.
By hypothesis, $\Sigma_e^{\rm app}$ has at most four elements for $e\in E(P)$
and at most two for $e\in V\times U$. For $f\in E$ and
$b\in\Sigma_f^{\rm app}$, let $I_{f,b}:=\mathbf1_{\{\sigma(f)=b\}}$. Then
$Z_{e,a}$ and $T_{r,w}/n$ are polynomials in these indicators, and no
indicator $I_{e,b}$ occurs in $Z_{e,a}$. The expectation $\mathbb EZ_{e,a}$ is
taken over the whole sample. Let $b_Z(f,b)$ and $b_T(f,b)$ be the sums of
coefficients of terms containing $I_{f,b}$ in $Z_{e,a}$ and $T_{r,w}/n$,
respectively.

Every $I_{f,b}$ in $Z_{e,a}$ has $f\ne e$, so
Lemma~\ref{lem:pr:wheel-codegrees} gives
$b_Z(f,b)\le\sum_{i\in\mathcal I:\,e,f\in\iota(i)}\Omega(i)\le K_{\rm cd}/n$.
A spoke at $w$ lies in at most $rn^{r-1}$ candidates in $\mathcal I^0_{r,w}$
and a rim edge in at most $2rn^{r-2}$, while a spoke at another hub lies in
none, as all spokes of a candidate are at its hub.
So~\eqref{eq:preparation:shared-coefficient-bound} gives
$b_T(f,b)\le2r\max\{A_r,0\}/n$. A term of $Z_{e,a}$ from a candidate of
length $q$ contains $2q-1$ indicators, and a term of $T_{r,w}/n$ contains
$2r$. For a given type and length $q$ of $i$, a given index $h$ and direction
with $e=e_{i,h}$, or a given index $h$ with $e=x_hw$ if $e$ is a spoke, the
root $e$ fixes two entries of $i$, by~\eqref{eq:mixed:ordered-physical-map}, or
the hub and one entry, respectively. So, for each of the at most $4q$ such
choices, at most $n^{q-1}$ candidates of length $q$ lie in $\mathcal I(e,a)$,
as $|U|\le n$. Hence, by
\eqref{eq:preparation:shared-coefficient-bound}, the sum of all $b_Z(f,b)$ is
at most $\sum_{q\in\mathcal L}(2q-1)4q\max\{A_q,0\}\le C$, and the sum of all
$b_T(f,b)$ is at most $2r\cdot n^r\max\{A_r,0\}n^{1-r}/n\le C$. By the choice
of $C$, also $b_Z(f,b),b_T(f,b)\le C/n$.

By hypothesis and Definition~\ref{def:four:local-interval-law},
$\sigma(vw)=\sigma_{\mathcal X}(vw)$ for $vw\in V\times U$, and the rim states
and the vectors $\xi_{w,x}=(A_{w,x},G_{w,x},B_{w,x})$ are all mutually
independent.
The value of $\sigma(vw)$ is determined by $G_{w,\pi^k(v)}$ for $-d\le k\le0$,
$A_{w,\pi^k(v)}$ for $-2d\le k\le d$, and $B_{w,v}$. All these variables
belong to the $3d+1$ vectors $\xi_{w,\pi^k(v)}$ with $-2d\le k\le d$.
Conversely, changing the vector at $(w,x)$ can affect only the
spokes $vw$ with $v\in\{\pi^{-d}(x),\ldots,\pi^{2d}(x)\}$.
As $\Sigma_{vw}^{\rm app}\subseteq\{\mathrm o_2,2\}$, the spoke indicators at
$vw$ are among $\ind_{\{\sigma(vw)=\mathrm o_2\}}$ and
$\ind_{\{\sigma(vw)=2\}}$.
Each depends on at most $3d+1$ vectors, and at most $2(3d+1)$ such indicators
depend on one vector. Each $I_{f,b}$ with $f\in E(P)$ depends only on
$\sigma(f)$, and at most four of them depend on $\sigma(f)$.

For a coordinate $j$, that is, a rim state or a vector $\xi_{w,x}$, let
$\gamma_j$ be the sum of $b_Z(f,b)$ over the indicators $I_{f,b}$ that depend
on $j$, and define $\gamma_j$ for $T_{r,w}/n$ in the same way with $b_T$.
Changing $j$ alone changes the polynomial by at most $\gamma_j$, as only the
terms containing such an indicator change, each by at most its coefficient.
By the counts above and $B_d=2(3d+1)\ge4$, at most $B_d$ indicators depend
on one coordinate, and each indicator depends on at most $B_d$ coordinates.
So the coefficient bounds above give
\begin{equation}
 \max_j\gamma_j\le\frac{CB_d}n,\qquad
 \sum_j\gamma_j\le CB_d,\qquad
 \sum_j\gamma_j^2\le\max_j\gamma_j\cdot\sum_j\gamma_j\le\frac{C^2B_d^2}n.
\label{eq:preparation:incidence-influences}
\end{equation}
If all $\gamma_j$ vanish, the sum is constant. Otherwise, by~\eqref{eq:preparation:incidence-influences}, McDiarmid's
bounded-differences inequality
(Theorem~\ref{thm:prelim:bounded-differences}), with the $\gamma_j$ playing the
roles of the $b_i$ and with deviation
$\eta_{\rm app}/2$ for $Z_{e,a}$ and $T_{r,w}/n$, gives failure probability at
most $2\exp(-c_dn)$ for each sum. There are at most $4n^2$ pairs $(e,a)$ and
$|\mathcal L|n$ pairs $(r,w)$. So a union bound proves
\eqref{eq:preparation:raw-concentration} with failure probability at most
$(4+|\mathcal L|)n^2\cdot2\exp(-c_dn)=C_dn^2\exp(-c_dn)$.
\end{proof}

\begin{lemma}
\label{lem:pr:wheel-codegrees-deletion}
Let $\mathcal I$ be a set of the unmarked and marked wheel candidates
defined above, with edge sets $\iota(i)=E_V(i)\cup E_U(i)$ and
required states $s_i$.
Suppose $n=|V|\ge1$, $|U|\le n$, the lengths $q_i$ belong to a fixed
finite set $\mathcal L$, and
$0\le\Omega(i)\le A_{q_i}n^{1-q_i}$.
There are constants $C_L,C_T$, depending only on $\mathcal L$ and
$(A_q)_{q\in\mathcal L}$, such that, for every assignment
$\sigma\in\prod_{e\in E}\Sigma_e$, every $u\ge0$ and
$F\subseteq P$ with $\Delta(F)\le un$,
\begin{equation}
0\le Z_{e,a}-Z^F_{e,a}\le C_Lu \quad (e\in E,\ a\in\Sigma_e^{\rm app}),\qquad 0\le T_{r,w}-T^F_{r,w}\le C_Tun
\quad (r\in\mathcal L,\ w\in U).
\label{eq:preparation:common-deletion}
\end{equation}
\end{lemma}
\begin{proof}
By~\eqref{eq:preparation:wheel-deletion}, only candidates
$i\in\mathcal I(e,a)$ with $e_{i,h}\in E(F)$ for some $h$ with
$e_{i,h}\ne e$ contribute to $Z_{e,a}-Z^F_{e,a}$. Fix the type and the length
$q$ of $i$, such an $h$, and the index $h_0$ and the direction with
$e=e_{i,h_0}$, or the index $h_0$ with $e=x_{h_0}w$ if $e$ is a spoke. The root
$e$ then fixes the entries with indices $h_0$ and $h_0+1$ (modulo $q$),
by~\eqref{eq:mixed:ordered-physical-map}, or the hub and $x_{h_0}$,
respectively. As $q\ge3$, and $h\ne h_0$ in the first case, one of
the indices $h$ and $h+1$ (modulo $q$) has an entry not fixed by the root,
which we choose last. Given the other entry, $e_{i,h}\in E(F)$ leaves at most
$\Delta(F)$ values for it, also for $h=q-1$ in a marked candidate, where
$e_{i,h}=\{x_{q-1},\pi(x_0)\}$ and $\pi$ is a bijection. The hub, if $e$ is a
rim edge, and the entries not fixed by the root are $q-1$ choices, each among at
most $n$ values as $|U|\le n$. So at most $n^{q-2}\Delta(F)$ candidates remain,
and by the coefficient bound and $\Delta(F)\le un$ their total coefficient is at
most $\max\{A_q,0\}u$.
Summing over the at most $4q^2$ choices of the type, $h_0$, the direction and
$h$, and over $q\in\mathcal L$, bounds the total coefficient of the contributing
candidates by $C_Lu$, where $C_L:=4\sum_{q\in\mathcal L}q^2\max\{A_q,0\}$. Every indicator in the defining products
lies in $[0,1]$, so $0\le Z_{e,a}-Z^F_{e,a}\le C_Lu$.
Both sums omit the root indicator $\ind_{\{\sigma(e)=a\}}$. Thus the bound holds for every $a\in\Sigma_e^{\rm app}$, even when $\sigma(e)\ne a$ or $e\in E(F)$.

A candidate $i$ with a nonzero term $\Omega(i)$ in $T_{r,w}-T^F_{r,w}$ is
realized and has $E_V(i)\cap E(F)\ne\varnothing$. So, for each of its $r$
distinct spokes $x_hw$, it lies in $\mathcal I(x_hw,\sigma(x_hw))$ and has the
term $\Omega(i)$ in $Z_{x_hw,\sigma(x_hw)}-Z^F_{x_hw,\sigma(x_hw)}$. As all
terms are nonnegative, summing the first bound over the at most $n$ spokes $vw$
with $\sigma(vw)\in\Sigma^{\rm app}_{vw}$ gives
$0\le r(T_{r,w}-T^F_{r,w})\le nC_Lu$, so we may take $C_T:=C_L$.
\end{proof}

\begin{lemma}
\label{lem:preparation:rounding}
Let $R\ge2$, $d,L\ge1$ be integers, let $C_{\rm cg}>0$, and let
$0<\lambda<\nu/2$ with $\nu\le1/100$. There are $\eta>0$ and $n_0$ such that
the following holds for $n\ge n_0$.
Let $\mathcal H$ be a hypergraph on at most $n^3$ vertices with edge sizes
between $2$ and $R$, and let $w:E(\mathcal H)\to\mathbb R_{\ge0}$ satisfy
$d_w(v)=1\pm\eta$ for every vertex $v$ and $d_w(u,v)\le C_{\rm cg}/n$ for distinct $u,v$.
Let $\mathcal S\subseteq2^{V(\mathcal H)}$ have at most $n^3$ members,
each of size at most $6n$. Let $\mathcal F$ be a family of at most $n^3$
functions $g:E(\mathcal H)\to[0,1]$. For each $g\in\mathcal F$, set
$W_g:=\sum_{h\in E(\mathcal H)}g(h)w(h)$, where $h$ ranges over the edge indices.
Let $t_g\ge\nu n/(100L^2)$ satisfy $W_g=(1-\nu)t_g\pm\lambda t_g/10$ for every $g\in\mathcal F$.
Then there is a matching $M$ in $\mathcal H$ such that
\begin{equation*}
 |S\setminus V(M)|\le\lambda n\quad(S\in\mathcal S),\qquad
 |S\setminus V(M)|\le\lambda n/(10d)\quad(S\in\mathcal S,\ |S|\le n),
\end{equation*}
and, writing $g(M):=\sum_{h\in M}g(h)$, we have
$g(M)=(1-\nu)t_g\pm\lambda t_g/5$ for every $g\in\mathcal F$.
\end{lemma}
\begin{proof}
Set $a:=\min\{\lambda/(10d),\nu/(200L^2)\}$ and $\gamma:=\lambda/(10d)$.
We apply the weighted hypergraph matching lemma (Lemma~\ref{lem:new:weighted-resource-matching}) with $R$ and $3$
playing the roles of $r$ and $B$, and with the present $C_{\rm cg}$, $a$ and
$\gamma$. We take $\eta$ to be the lemma's $\eta_0$, and $n_0$ to be the
maximum of $3$ and the lemma's $n_0$. We use all $g\in\mathcal F$ and those
$S\in\mathcal S$ with $|S|\ge\lambda n/(10d)$, which satisfy
$an\le|S|\le6n\le n^3$ as $n\ge3$. Since $a\le\nu/(200L^2)$,
$t_g\ge\nu n/(100L^2)$, $\nu\le1/100$ and $\lambda<\nu/2$, we have
$an\le t_g/2\le W_g\le t_g$. The resulting matching $M$ satisfies $|S\setminus V(M)|\le\gamma|S|$
for each such $S$ and $|g(M)-(1-\nu)t_g|\le\gamma W_g+\lambda t_g/10\le\lambda t_g/5$ for
every $g\in\mathcal F$.
Since $|S|\le6n$ and $\gamma\le\lambda/10$, we have $\gamma|S|\le\lambda n$. If $|S|\le
n$, then $\gamma|S|\le\lambda n/(10d)$. For the omitted sets, $|S\setminus
V(M)|\le|S|<\lambda n/(10d)$ already gives both bounds.
\end{proof}

\subsection{Proof of Proposition~\ref{prop:family:ordinary-preparation}}

The proof of Theorem~\ref{thm:family:fixed-set} applies
Proposition~\ref{prop:family:ordinary-preparation} to each remaining
ordinary class, and the proof of Lemma~\ref{lem:family:single-copy}
applies it with $\varrho=1$.
Before sampling, we reserve equally many cycle components of length $r_*$
in all prescribed factors, and
Proposition~\ref{prop:completion:ordinary-construction} supplies $I$, $J$
and $\pi$. We then sample once. The event $\mathcal E_{\rm ord}$ of
Claim~\ref{clm:ordinary:event} supplies the extended subgraph $\mathcal A$ of that
proposition and the estimates on the sample used for every permitted
corrected graph $S$.
For each such $S$, we pack most of the unreserved part of each factor,
formed by its cycle components that are not reserved, with wheels
(Claim~\ref{clm:ordinary:packing} and Lemma~\ref{lem:images:residual-prescriptions}), and embed the rest of it
greedily, respecting the prescribed images
(Claim~\ref{clm:ordinary:embedding}).
The unused rim edges and spokes form an ordinary $r_*$-wheel-divisible
completion host $\mathcal R$ that satisfies
\eqref{item:completion:perturbation:ordinary}
(Claim~\ref{clm:ordinary:residual}).
Proposition~\ref{prop:completion:ordinary-construction} decomposes
$\mathcal R$ into $r_*$-wheels, and at each hub $w$ the rims of its wheels,
together with the embedded unreserved part, form a copy of $F_w$.

The proof follows the proof of Keevash and
Staden~\cite[Section~9.2]{KeevashStaden2022} in their Case~$\ell^*$, where
the same number of $\ell^*$-cycles, linear in $n$, is set aside in each factor
before the approximate decomposition, and an exact decomposition
lemma~\cite[Lemma~8.2]{KeevashStaden2022} completes the factors at the
end. The beginning of
Part~\ref{part:main-proof} describes what differs.

\begin{proof}[Proof of Proposition~\ref{prop:family:ordinary-preparation}]
\startlocalclaims
Let $\vartheta,\alpha_0,\epsilon_{\max},\varrho_*,\beta,r_*$ be given. We
may assume $\alpha_0<1/2$, since otherwise $\vartheta\ge1/2$ gives
$(\vartheta+\alpha_0)n\ge n>D$ for every $D$-regular simple graph on $n$
vertices.
Set $s_0:=\beta/100$ and $C_0:=8$, and let
$\beta_{\rm raw}:=\min\{\alpha_0,1/4\}\varrho_*^2s_0^3/512$, which is the
constant $\beta_{\rm list}$ of Lemma~\ref{lem:list:raw} with
$\min\{\alpha_0,1/4\}$, $\varrho_*s_0/4$ and $s_0/2$ playing the roles of
$\alpha_{\rm list}$, $p_{\rm list}$ and $s_{\rm list}$. Set
$\beta_E:=\beta_{\rm raw}/2$ and $a_E:=e^{-3}s_0^2\varrho_*/64$.
Fix an integer $c\ge\max\{8,c_{\rm succ}(\alpha_0/4)\}$, with
$c_{\rm succ}$ from Theorem~\ref{thm:four:successor-kernel}, and let
$B_{\rm succ}$ be the constant of that theorem for this $c$, with
$\alpha_0/4$ playing the role of $\beta$.
Choose integers $L_{\rm ord},d$ and constants with
\begin{equation*}
 0<\xi\ll\tau\ll\eta_{\rm app}\ll\eta_{\rm match}\ll\lambda
 \ll\frac{1}{L_{\rm ord}}\ll\frac{1}{d}\ll\nu\ll t_{\rm prep}\ll\epsilon
 \ll\epsilon_{\max},\alpha_0,\varrho_*,\beta,\frac{1}{r_*},\frac{1}{c}.
\end{equation*}
Let $\mathcal L_*:=\{3,4,\ldots,\max\{L_{\rm ord},c\}\}$. For
$q\in\mathcal L_*$, let $B_\lambda(q)$ be the constant $B_\lambda$ of
Theorem~\ref{thm:four:dense-spread} with $q$ and $\alpha_0$ playing the
roles of $\ell$ and $\alpha$, and set
$A_q:=8^q\varrho_*^{-q}\max\{B_\lambda(q),B_{\rm succ}\}$.
Let $K_{\rm cd}$ be the constant of Lemma~\ref{lem:pr:wheel-codegrees},
and $C_L,C_T$ those of Lemma~\ref{lem:pr:wheel-codegrees-deletion}, for
$\mathcal L_*$ and these $A_q$, and set
$C_{\rm prep}:=\max\{1,K_{\rm cd},C_L,C_T\}$. We take $\eta_{\rm match}$
at most the constant $\eta$ of Lemma~\ref{lem:preparation:rounding} with
$2\max\{L_{\rm ord},c\}$, $L_{\rm ord}$ and $C_{\rm prep}$ playing the
roles of $R$, $L$ and $C_{\rm cg}$.
These constants do not depend on $\chi$ or on the input graphs. Given
$\chi$, let $M_{\rm abs}$ be the integer of
Proposition~\ref{prop:completion:ordinary-construction} with $r_*$,
$s_0/2$, $2t_{\rm prep}$ and $1$ playing the roles of $r$, $s_*$,
$\zeta_{\rm rem}$ and $L_0$, set $B_{\rm abs}:=4M_{\rm abs}^2$, and let
$1/n\ll\chi,\xi$.

The assumed degree bound is
\begin{equation}\label{eq:family:OH.HP.1}
    D\ge(\vartheta+\alpha_0)n.
\end{equation}
Since $\varrho\ge\varrho_*>0$ and $\beta>0$, the set $U$ is nonempty and
each $F_w$ has a component of length $r_*$, so
$\delta_{C_{r_*}}\le\vartheta$. Thus \eqref{eq:family:OH.HP.1} gives
$D\ge(\delta_{C_{r_*}}+\alpha_0)n$, the degree hypothesis of
Proposition~\ref{prop:completion:ordinary-construction}. As
$\vartheta\ge1/2$ and $P$ is $D$-regular, \eqref{eq:family:OH.HP.1} also
gives $\delta(P)\ge(1/2+\alpha_0/4)n$, so $P$ satisfies the degree
hypotheses of Theorem~\ref{thm:four:successor-kernel} with
$\alpha_0/4$ playing the role of $\beta$.

\subsubsection*{Reservation and sampling}
\label{step:ordinary:sample}
Set $M:=|U|$, so that $\varrho=2M/D$ and $\varrho_*n/4\le M\le n$. For
$w\in U$ and $r\ge3$, let
$f_{r,w}:=r\,\#\{\text{components of }F_w\text{ of length }r\}/n$ be the
fraction of vertices of $F_w$ in $r$-cycles. By hypothesis,
$f_{r_*,w}\ge\beta$ for every $w\in U$. We fix a cyclic orientation of
every cycle of each $F_w$ and regard $F_w$ as a vertex-disjoint union of
directed cycles.
Set $k_*:=\lfloor s_0n/r_*\rfloor$ and $s:=r_*k_*/n$, so that
$s\in[s_0/2,s_0]$ for sufficiently large $n$. Before sampling, we reserve
for completion a family $\mathcal C_w$ of $k_*$ distinct cycle components
of $F_w$ of length $r_*$ for each $w\in U$, which exist as
$f_{r_*,w}\ge\beta\ge s$.
Let $F_w^\circ$, the unreserved part of $F_w$, be the union of the cycle
components of $F_w$ that we have not reserved for completion. Thus
$F_w^\circ=F_w-V(\bigcup\mathcal C_w)$.
A corrected graph $S$ is required to satisfy
\begin{equation}\label{eq:family:OH.HP.5}
    d_S(v)=2M\quad(v\in V),\qquad \Delta(S\triangle S^0)\le\xi n
\end{equation}
and, for the sets $I$ and $A$ chosen below before $S$,
\begin{equation}\label{eq:family:OH.HP.6}
    S[I]=S^0[I],\qquad A\subseteq E(S).
\end{equation}

\paragraph{Component fractions and sampling probabilities.}
For the unreserved part, set $f'_{r,w}:=f_{r,w}-s\mathbf1_{\{r=r_*\}}$,
the fraction of the $n$ vertices that lie in $r$-cycles of $F_w^\circ$,
and $\ell_w:=\sum_{r>L_{\rm ord}}f'_{r,w}$. Thus
$\sum_rf'_{r,w}=1-s$. Let
$\mathcal R_w:=\{r\le L_{\rm ord}:f'_{r,w}\ge\nu/(100L_{\rm ord})\}$
be the set of short cycle lengths used in the approximate packing at $w$,
and set
\begin{equation*}
a_w:=
\begin{cases}
(1-\nu)\ell_w/c,&\ell_w\ge\nu/100,\\
0,&\ell_w<\nu/100,
\end{cases}
\end{equation*}
\begin{equation*}
f_{{\rm pack},w}:=(1-\nu)\sum_{r\in\mathcal R_w}f'_{r,w},
\qquad b_w:=(c-1)a_w+f_{{\rm pack},w},
\qquad u_w:=1-s-a_w-b_w.
\end{equation*}
In the sampling below, $s$, $a_w$ and $b_w$ are the probabilities that a
pair $vw$ is a completion spoke, a type-$K$ spoke for approximate packing
and a type-$0$ spoke for approximate packing, respectively. The ordinary
random completion subgraph has no types
(Definition~\ref{def:ordinary-local-reference}).
If $\ell_w\ge\nu/100$, then by \eqref{eq:family:OH.6.1} below, the
approximate-packing intervals at $w$ number about $a_wn/d$, so the paths of
length $cd$ chosen for them later use about $ca_wn=(1-\nu)\ell_wn$
edges of the cycles of $F_w^\circ$ longer than $L_{\rm ord}$.

The fraction omitted from approximate packing is
$o_w:=\sum_{r\le L_{\rm ord},\ r\notin\mathcal R_w}f'_{r,w}
+\ell_w\mathbf1_{\{\ell_w<\nu/100\}}\le2\nu/100$. Hence
\begin{equation}
u_w=\nu(1-s)+(1-\nu)o_w,
\qquad \nu/2\le u_w\le2\nu.
\label{eq:family:OH.3.5}
\end{equation}
A pair $vw$ will be unassigned with probability $u_w$. In the proof of
\eqref{eq:family:OH.8.9}, the lower bound in \eqref{eq:family:OH.3.5}
leaves at least $\nu n/4$ vertices in the subgraph of each $F_w^\circ$
still to be embedded after the approximate packing, which gives room for
the prescribed images used later.
Moreover,
\begin{equation*}
0\le a_w\le1/c\le1/8,
\qquad b_w=1-s-u_w-a_w\ge1/2.
\end{equation*}
Since $a_w\le1/8$, $s+b_w=1-u_w-a_w$ and $u_w\ge\nu/2\ge a_w/d$ (as
$a_w\le1/c$ and $1/d\ll\nu$), the functions $(a_w),(b_w)$ satisfy
\eqref{eq:completion:ordinary-pair-feasibility}. As $s\in[s_0/2,1/100]$,
we may apply Proposition~\ref{prop:completion:ordinary-construction} with
$r_*$, $s_0/2$, $2t_{\rm prep}$, $1$, $a_w$ and $b_w$ playing the roles of
$r$, $s_*$, $\zeta_{\rm rem}$, $L_0$, $a_u$ and $b_u$, to choose $I,J$ and
$\pi$ before sampling the states of the edges of $P$ and of the pairs
$vw\in V\times U$. As $\epsilon\le\epsilon_{\max}$, we have
$|I|\le\epsilon_{\max}n$.

\paragraph{Sampling the spokes at each hub.}

We sample the assignments $(\sigma_{\mathcal X}(vw))_{v\in V,w\in U}$ according to
Definition~\ref{def:ordinary-local-reference} with parameters
$s,d,(a_w),(b_w)$.
Let $O_w:=\{v\in V:\sigma_{\mathcal X}(vw)=\mathrm o_1\}$ and
$B_w^{(2)}:=\{v\in V:\sigma_{\mathcal X}(vw)=\mathrm o_2\}$.
Let $Y_w$ be the union of the color-$2$ intervals and let $E_w^+$
be the set of their terminal successors.
Then
\begin{equation}
 O_w\cap(B_w^{(2)}\cup Y_w\cup E_w^+)=\varnothing,
 \qquad B_w^{(2)}\cap(Y_w\cup E_w^+)=\varnothing.
 \label{eq:family:OH.3.7}
\end{equation}
For every $v\in V$ and $w\in U$, $\sigma_{\mathcal X}(vw)$ takes the values
$\mathrm o_1,\mathrm o_2,2$ with probabilities $s,b_w,a_w$, respectively
(Lemma~\ref{lem:interval:raw-law}).

\paragraph{Sampling the edges of $P$.}

Set
\begin{equation*}
p:=\frac1D\sum_{w\in U}(b_w+a_w),
\qquad \bar u:=\frac1M\sum_wu_w.
\end{equation*}
By the definitions of $p$, $\bar u$ and $u_w$, we have
$p=(\varrho/2)(1-s-\bar u)$, and \eqref{eq:family:OH.3.5} gives
$p\ge\varrho_*/4$.
Independently for each $e\in E(P)$, and independently of the arrays
$(A_{w,a}),(G_{w,a}),(B_{w,x})$ determining the spoke assignments, we
choose its state: completion with probability $\varrho s$, approximate
packing with probability $2p$, unassigned in this class with probability
$\varrho\bar u$, or outside this class with probability $1-\varrho$.
These probabilities sum to one, since
\begin{equation*}
\varrho s+2p+\varrho\bar u=\varrho.
\end{equation*}
Independently for each edge, of these states and of the arrays
$(A_{w,a}),(G_{w,a}),(B_{w,x})$, we choose either orientation with probability $1/2$. Thus an edge is assigned to
approximate packing with a specified direction with probability $p$.
Let $S^0$ be the spanning subgraph of $P$ formed by the edges in the
completion, approximate-packing or unassigned state. Its edges are
retained from $P$ independently with probability $\varrho$.

\paragraph{Distance conditions for approximate packing.}

Ordinary completion uses edges $xy\in E(P)$ with
$\operatorname{dist}_\pi(x,y)>3d$. For approximate packing, every
physical rim edge $xy$ satisfies the stronger condition
\begin{equation}
\operatorname{dist}_\pi(x,y)>3d+2.
\label{eq:family:OH.4.1}
\end{equation}
A packing edge has no type, so it may lie on an unmarked or on a marked rim,
and either of its orientations may be sampled. For either orientation, its auxiliary endpoints then
have $\pi$-distance greater than $3d$, both at an unmarked position and at
a marked closing position. The excluded physical rim edges form a graph of
maximum degree at most $6d+4$.

\paragraph{Unassigned edges and spokes.}
Let $G_{\rm un}$ be the graph of physical edges in the unassigned state,
and set $T_w:=V\setminus(O_w\cup B_w^{(2)}\cup Y_w)$
and $H_{\rm un}^{\rm raw}:=(V,U;\{vw:v\in T_w\})$. By the spoke
probabilities above, $\Pr(v\in T_w)=1-s-b_w-a_w=u_w$ for all $v\in V$ and
$w\in U$.
Claim~\ref{clm:ordinary:event} gives a sampling event $\mathcal E_{\rm ord}$
on which the following degree estimates for $G_{\rm un}$ and
$H_{\rm un}^{\rm raw}$ hold simultaneously.
\begin{equation}
\begin{gathered}
 d_{G_{\rm un}}(v;I)=\varrho\bar u\,d_P(v;I)\pm n^{3/4},\qquad
 d_{G_{\rm un}}(v)=\varrho\bar u D\pm n^{3/4}\quad(v\in V),\\
 |T_w\cap I|=u_w|I|\pm n^{3/4},\qquad
 |T_w|=u_wn\pm n^{3/4}\quad(w\in U),\\
 |\{w\in U':v\in T_w\}|=\sum_{w\in U'}u_w\pm n^{3/4}
 \quad(v\in V,\ U'\in\{J,U\}).
\end{gathered}
\label{eq:preparation:ord-unassigned-counts}
\end{equation}
\paragraph{Weights for approximate packing in an ordinary class.}
Let $\mathcal L_{\rm app}:=\bigcup_{w\in U}\mathcal R_w$ be the set of lengths allowed for
unmarked candidates at one or more hubs.
We record the type and length of a candidate by a pair in $\mathfrak J:=(\{0\}\times\mathcal
L_{\rm app})\mathbin{\dot\cup}\{(K,c)\}$, with tuple lengths
$q_{(0,r)}:=r$ and $q_{(K,c)}:=c$. For $j\in\mathfrak J$, let $\mathcal T_j\subseteq V^{q_j}$
consist of the pairwise $(3d,\pi)$-separated
ordered tuples whose physical rim edges lie in $E(P)$ and satisfy \eqref{eq:family:OH.4.1}.
These edges are $\{x_i,x_{i+1}\}$ for $0\le i<q_j$, with $x_{q_j}:=x_0$, except that the final
edge is $\{x_{c-1},\pi(x_0)\}$ when $j=(K,c)$. Each tuple has distinct physical edges
(Section~\ref{subsec:preparation:shared-candidates}).
The candidate index set is
\begin{equation*}
\mathcal I^{\rm ord}_{\rm app} :=\{(0,w,r,\mathbf x):w\in U,\ r\in\mathcal R_w,\ \mathbf x\in\mathcal
T_{(0,r)}\} \mathbin{\dot\cup}\{(K,w,c,\mathbf x):w\in U,\ a_w>0,\ \mathbf x\in\mathcal T_{(K,c)}\}.
\end{equation*}
Let $\mathcal I_{\rm app}:=\mathcal I^{\rm ord}_{\rm app}$. We use
$E_V(i),E_U(i)$ and $\iota(i)$ from \eqref{eq:mixed:physical-incidence},
with $E=E(P)\mathbin{\dot\cup}(V\times U)$.
The set $\mathcal I_{\rm app}$ and the weightings, required states and
coefficients defined below do not depend on the sample. They are fixed
before sampling, as \eqref{eq:preparation:raw-concentration} requires.

For each $j\in\mathfrak J$, we fix a weighting
$\lambda_j:\mathcal T_j\to\mathbb R_{>0}$ as follows, and write
$\lambda_r:=\lambda_{(0,r)}$ and $\lambda_{\rm mark}:=\lambda_{(K,c)}$.
For $r\in\mathcal L_{\rm app}$, we have $r\in\mathcal R_w$ for some $w$, so
$f'_{r,w}>0$ and $F_w$ has a component of length $r$. Hence
$\delta_{C_r}\le\vartheta$, and \eqref{eq:family:OH.HP.1} gives
$\delta(P)=D\ge(\delta_{C_r}+\alpha_0)n$. Thus
Theorem~\ref{thm:four:dense-spread}, applied with $P$, $r$ and $\alpha_0$
playing the roles of $G$, $\ell$ and $\alpha$, gives a fractional
$C_r$-decomposition of $P$ whose $r$-cycles have weights between
$B_\lambda(r)^{-1}n^{2-r}$ and $B_\lambda(r)n^{2-r}$. Each unmarked tuple
records a starting vertex and a direction of traversal of its underlying
$r$-cycle, and $\lambda_r$ gives it the weight of that cycle.
Let $\lambda_{\rm mark}$ be the restriction to $\mathcal T_{(K,c)}$ of the
weighting $\lambda_K$ of Theorem~\ref{thm:four:successor-kernel}, applied
with $P$, $\alpha_0/4$, $3d$ and $\tau/2$ playing the roles of $G$,
$\beta$, $b$ and $\tau$.
For each $r\in\mathcal L_{\rm app}$, define
$\eta_r:U\to\mathbb R_{\ge0}$ by
$\eta_r(w):=(1-\nu)f'_{r,w}/b_w$ when $r\in\mathcal R_w$,
and $\eta_r(w):=0$ otherwise.

At each rim position $h$ of a candidate $i$, including the closing
position of a marked candidate, the edge $e_{i,h}$ must be in the
approximate-packing state with orientation $\vec e_{i,h}$, an event of
probability $p$. The sampling assigns no type to $e_{i,h}$.
An unmarked candidate requires $\sigma_{\mathcal X}(x_hw)=\mathrm o_2$ for
$0\le h<r$, and a marked candidate requires
$\sigma_{\mathcal X}(x_0w)=2$ and $\sigma_{\mathcal X}(x_hw)=\mathrm o_2$
for $1\le h<c$.
On $\mathcal I^{\rm ord}_{\rm app}$ let
\begin{equation}
 \Omega^{\rm ord}(K,w,c,\mathbf x)
 :=\frac{\lambda_{\rm mark}(\mathbf x)}{Dp^c b_w^{c-1}},\qquad
 \Omega^{\rm ord}(0,w,r,\mathbf x)
 :=\frac{\eta_r(w)\lambda_r(\mathbf x)}{rDp^r b_w^{r-1}}.
\label{eq:preparation:ord-coefficients}
\end{equation}
Let
$\Omega:=\Omega^{\rm ord}$. Let $\sigma_{\rm app}(e)$ record the sampled state
of $e\in E(P)$, including its direction when assigned to approximate packing,
and set $\sigma_{\rm app}(vw):=\sigma_{\mathcal X}(vw)$ for $vw\in V\times U$.
For $e=xy\in E(P)$ satisfying \eqref{eq:family:OH.4.1},
let $\Sigma_e^{\rm app}$ consist of the two orientation states for approximate packing.
For other $e\in E(P)$, let $\Sigma_e^{\rm app}:=\varnothing$. For $e=vw\in V\times U$,
let $\Sigma_e^{\rm app}:=\{\mathrm o_2,2\}$, the two values of $\sigma_{\mathcal X}(vw)$
used by approximate packing.
The root-state pairs of positive probability form the set
\begin{equation}
 \mathcal R_{\rm app}^+
 :=\{(e,a):e\in E,\ a\in\Sigma_e^{\rm app},\ \Pr(\sigma_{\rm app}(e)=a)>0\}.
\label{eq:preparation:ord-root-domain}
\end{equation}
Let $\vec G_{\rm app}$ be the digraph on $V$ containing $x\to y$ exactly
when $e=\{x,y\}\in E(P)$ and the sampled state $\sigma_{\rm app}(e)\in\Sigma_e^{\rm app}$
orients $e$ from $x$ to $y$.
Let $H_{\rm app}^0,H_{\rm app}^K$ be the bipartite graphs on $(V,U)$ with
\begin{equation*}
 E(H_{\rm app}^0):=\{vw:v\in B_w^{(2)},\ w\in U\},\qquad
 E(H_{\rm app}^K):=\{vw:v\in Y_w,\ w\in U\}.
\end{equation*}
Let $\mathcal H:=\mathcal H(\sigma_{\rm app})$ in
\eqref{eq:preparation:incidence-hypergraph}, with $\mathcal I_{\rm app}$
playing the role of $\mathcal I$, and
with $s_i(f)$ the state required above by candidate $i$ at
$f\in\iota(i)$. Then
\begin{equation}
 V(\mathcal H)=
 \{\{x,y\}:(x,y)\in E(\vec G_{\rm app})\}
 \mathbin{\dot\cup}E(H_{\rm app}^0)\mathbin{\dot\cup}E(H_{\rm app}^K),
 \label{eq:preparation:ord-wheel-hypergraph}
\end{equation}
and its hyperedges are the realized candidate wheels, retaining their
indices. For $F\subseteq P$, use $\mathcal H_F,\Omega_F$ and the sums
$Z^F_{e,a},T^F_{r,w}$ in
\eqref{eq:preparation:wheel-deletion}--\eqref{eq:preparation:wheel-potential}.

\paragraph{The common sampling event.}
Let $P_{\rm el}:=P-\{xy\in E(P):\operatorname{dist}_\pi(x,y)\le3d\}$, and
let $G_1$ consist of the edges of $P_{\rm el}$ in the completion state.
The events $e\in E(G_1)$ for $e\in E(P_{\rm el})$ are mutually
independent, each with probability $\varrho s$, and independent of the
spoke assignments.
Let $D_1^{\rm raw}$ be the orientation of $G_1$ given by the chosen
orientations, and let $H_1^{\rm raw}$ be the bipartite graph on $(V,U)$
with $E(H_1^{\rm raw}):=\{vw:v\in O_w,\ w\in U\}$. Then
$\mathcal B:=(G_1,H_1^{\rm raw})$ is the ordinary random completion subgraph with
parameters $\varrho,s,d,(a_w),(b_w)$
(Definition~\ref{def:ordinary-local-reference}).
For each $w$, set $m_w:=|\mathcal X_w^2|$.
Let $\mathcal E_{\rm comp}$ be the event that
Proposition~\ref{prop:completion:ordinary-construction} supplies
one $\mathcal A$ for which its conclusion holds for every ordinary
$r_*$-wheel-divisible completion host $\mathcal R$ satisfying
\eqref{item:completion:perturbation:ordinary}, with this random completion
subgraph $\mathcal B$.
Its failure probability is at most $\chi+n^{-12}$.

\Needspace{8\baselineskip}
\begin{localclaim}\label{clm:ordinary:event}
There is an event $\mathcal E_{\rm ord}\subseteq\mathcal E_{\rm comp}$
on which the following conclusions hold simultaneously.
\begin{enumerate}[label=\textup{(\roman*)}]
\item The potential loads $Z_{e,a}$, total weights $T_{r,w}$ of
realized unmarked wheel candidates, and weighted codegrees satisfy
\begin{equation*}
 Z_{e,a}=1\pm \eta_{\rm app}\quad((e,a)\in\mathcal R_{\rm app}^+),\qquad
 d_\Omega^{\mathcal H}(e,f)\le K_{\rm cd}/n\quad(e\ne f\in V(\mathcal H)),
\end{equation*}
\begin{equation*}
 T_{r,w}=(1-\nu)f'_{r,w}n/r\pm \eta_{\rm app}n
 \quad(r\in\mathcal R_w,\ w\in U).
\end{equation*}
\item For each $w\in U$,
\begin{equation}
 |Y_w|=a_wn\pm n^{3/4},\qquad
 m_w=a_wn/d\pm n^{3/4}/d.
 \label{eq:family:OH.6.1}
\end{equation}
With $E_w^{\rm end}:=\{a,\pi^d(a):I_a\in\mathcal X_w^2\}$ for each $w\in U$, we have
\begin{equation}
 |\{w\in U:v\in E_w^{\rm end}\}|\le2n/d\quad(v\in V).
 \label{eq:family:OH.6.2}
\end{equation}
The degree estimates for $G_{\rm un}$ and $H_{\rm un}^{\rm raw}$ in \eqref{eq:preparation:ord-unassigned-counts} also hold.
\item Each list $O_w$ is $\beta_{\rm raw}$-extending in $D_1^{\rm raw}$
(Definition~\ref{def:lists:extending}). For all distinct $x,y\in V$,
\begin{equation}
 |N_{H_1^{\rm raw}}(x)\cap N_{H_1^{\rm raw}}(y)|\ge2a_En.
 \label{eq:family:ordinary-common-index}
\end{equation}
\end{enumerate}
Moreover,
\begin{equation*}
 \Pr(\mathcal E_{\rm ord})\ge1-\chi-n^{-10}.
\end{equation*}
\end{localclaim}
\begin{proof}
The loads follow from the weight sums at a prescribed edge or vertex and
\eqref{eq:preparation:raw-concentration}, the counts from McDiarmid's inequality
(Theorem~\ref{thm:prelim:bounded-differences}), and the lists from Lemma~\ref{lem:list:raw}.

\paragraph{Weights at a prescribed edge or vertex position.}
For $j\in\mathfrak J$, write $\vec e_{j,\ell}(\mathbf x)$ for the
directed physical edge at position $\ell$ of a tuple $\mathbf x$, as in
\eqref{eq:mixed:ordered-physical-map},
and let $v_{j,\ell}(\mathbf x):=x_\ell$ for $0\le\ell<q_j$.
For an unmarked tuple of length $r$, use $x_r:=x_0$.
The functions $(\lambda_j)_{j\in\mathfrak J}$ have positional error $\tau$ if
\begin{equation*}
 \sum_{\substack{\mathbf x\in\mathcal T_j\\\vec e_{j,\ell}(\mathbf x)=\vec e}} \lambda_j(\mathbf x)=1\pm \tau,\qquad
 \sum_{\substack{\mathbf x\in\mathcal T_j\\v_{j,\ell}(\mathbf x)=v}} \lambda_j(\mathbf x)=D\pm \tau D
\end{equation*}
for every $j\in\mathfrak J$, $0\le\ell<q_j$, every $v\in V$,
and every directed physical edge $\vec e=(x,y)$ with
$xy\in E(P)$ and $\operatorname{dist}_\pi(x,y)>3d+2$.

Every ordered tuple of distinct vertices traversing an $r$-cycle of $P$
gets the weight of that cycle, and $\lambda_r$ is the restriction of this
weighting to $\mathcal T_{(0,r)}$. Before restriction, for each fixed $\ell$,
the tuples with $(x_\ell,x_{\ell+1})=(x,y)$ have total weight one for each
$(x,y)$ with $xy\in E(P)$, as the $r$-cycles through $xy$ have total weight
one and each has one such traversal. The tuples with $x_\ell=x$ have total
weight $D$, as each of the $D$ edges at $x$ lies in $r$-cycles of total
weight one, and each $r$-cycle through $x$ uses two of these edges and has
two such traversals.
For a physical edge $x\to y$ in the stated range, its two fixed entries
are $(3d,\pi)$-separated even at the marked closing position:
$\operatorname{dist}_\pi(x,\pi^{-1}(y))>3d$.
The fixed edge also satisfies \eqref{eq:family:OH.4.1}.
Before restriction to $\mathcal T_j$, the tuple weights supplied by
Theorems~\ref{thm:four:dense-spread} and~\ref{thm:four:successor-kernel}
are $O(n^{2-q_j})$. The count in Section~\ref{subsec:preparation:shared-candidates}
therefore bounds the weight lost at a prescribed position by $O(1/n)$
for each such edge and $O(1)$ for each vertex. For sufficiently large $n$ these losses are at most
$\tau/2$ and $\tau D/2$, respectively. Before restriction the unmarked
sums are exact. The marked edge and vertex sums before restriction are $1\pm\tau/2$ and
$D\pm\tau D/2$, respectively.
Thus the restricted weights have positional error at most $\tau$.

The definitions of $b_w$ and $\eta_r(w)$ give
\begin{equation}
\sum_r\eta_r(w)=1-\frac{(c-1)a_w}{b_w}.
\label{eq:family:OH.5.2}
\end{equation}

\paragraph{Expected loads on physical rim edges and spokes.}

Using the candidate weights in \eqref{eq:preparation:ord-coefficients}, we compute
$\mathbb EZ_{e,a}$ for $(e,a)\in\mathcal R_{\rm app}^+$ and $\mathbb ET_{r,w}$ for
$w\in U$ and $r\in\mathcal R_w$. For each candidate $i$, the $(3d,\pi)$-separation
of its entries $x_h$ makes the events $\sigma_{\mathcal X}(x_hw)=s_i(x_hw)$
at its spokes independent (Lemma~\ref{lem:interval:raw-law}).
The events $\sigma_{\rm app}(f)=s_i(f)$ at its physical
rim edges are independent of each other and of those spoke events, since the
rim edges are distinct and sampled independently of the spoke assignments.
So a marked candidate $i=(K,w,c,\mathbf x)$ is realized with probability
$p^ca_wb_w^{c-1}$, an unmarked candidate $i=(0,w,r,\mathbf x)$ with probability
$p^rb_w^r$, and these give, respectively,
\begin{equation*}
 \Omega(i)\Pr(i\text{ realized})=a_w\lambda_{\rm mark}(\mathbf x)/D,\qquad
 \Omega(i)\Pr(i\text{ realized})=\eta_r(w)b_w\lambda_r(\mathbf x)/(rD).
\end{equation*}
In the sum \eqref{eq:preparation:wheel-deletion} with $F=\varnothing$, each
product omits the indicator of $\sigma_{\rm app}(e)=a$, and this event is
independent of the other events of each $i\in\mathcal I(e,a)$. Hence
$\Pr(\sigma_{\rm app}(e)=a)\,\mathbb EZ_{e,a}=\sum_{i\in\mathcal I(e,a)}\Omega(i)\Pr(i\text{ realized})$.
In this sum, we replace the total $\lambda_j$-weight of the tuples with $x_\ell=v$
by $D$ at each position $\ell$ if $e=vw$ is a spoke, and of those with
$\vec e_{j,\ell}(\mathbf x)=(x,y)$ by $1$ at each position $\ell$ if $e\in E(P)$, where
$x\to y$ is the direction specified by $a$. This gives $a_w$ for $(vw,2)$ and
$(c-1)a_w+b_w\sum_r\eta_r(w)=b_w$ for $(vw,\mathrm o_2)$, by \eqref{eq:family:OH.5.2}.
For a rim root, it gives $D^{-1}\sum_w(ca_w+b_w\sum_r\eta_r(w))=D^{-1}\sum_w(a_w+b_w)=p$,
as the marked candidates contribute at all $c$ positions, including the closing
position, where $x_{c-1}=x$ and $x_0=\pi^{-1}(y)$, and the unmarked ones at all $r$
positions.
These are the probabilities of the respective root states.
If $a_w=0$, then $(vw,2)\notin\mathcal R_{\rm app}^+$, and
$\mathcal I^{\rm ord}_{\rm app}$ has no marked candidate with hub $w$.
As the replaced totals have nonnegative coefficients, the positional error bounds
for $\lambda_r$ and $\lambda_{\rm mark}$ show that restoring them changes the sum by
at most $\tau$ times its value before restoration. Dividing by
$\Pr(\sigma_{\rm app}(e)=a)>0$ gives $\mathbb EZ_{e,a}=1\pm\tau$ for all
$(e,a)\in\mathcal R_{\rm app}^+$.
Finally, $\mathbb ET_{r,w}$ is the sum of $\Omega(i)\Pr(i\text{ realized})$ over
$i\in\mathcal I^0_{r,w}$, and the bound for tuples with $x_0=v$, summed over $v\in V$,
gives total tuple weight $(1\pm\tau)Dn$. Hence
$\mathbb ET_{r,w}=(1\pm\tau)\eta_r(w)b_wn/r=(1\pm\tau)(1-\nu)f'_{r,w}n/r$.

\paragraph{Concentration and codegrees.}
In \eqref{eq:preparation:ord-coefficients}, use $D/n\ge1/2$,
$p\ge\varrho_*/4$, $b_w\ge1/2$, $\eta_r(w)\le1/b_w$ and the upper bounds
on the weights in Theorems~\ref{thm:four:dense-spread}
and~\ref{thm:four:successor-kernel}. Then $\Omega(i)\le A_{q_i}n^{1-q_i}$
for every $i\in\mathcal I_{\rm app}$. This derivation uses no lower bound
on the $a_w$, some of which may be zero, since no denominator in
\eqref{eq:preparation:ord-coefficients} has a factor $a_w$.

We apply \eqref{eq:preparation:raw-concentration} with $\mathcal L_*$ and
$\mathcal I_{\rm app}$ playing the roles of $\mathcal L$ and $\mathcal I$.
The coefficient bound just proved verifies
\eqref{eq:preparation:shared-coefficient-bound}. Thus $Z_{e,a}$ is within
$\eta_{\rm app}/2$ of its mean for every $(e,a)\in\mathcal R_{\rm app}^+$
in \eqref{eq:preparation:ord-root-domain}, and on the same event $T_{r,w}$
is within $\eta_{\rm app}n/2$ of its mean for every $w\in U$ and
$r\in\mathcal R_w$.
Together with the values of $\mathbb EZ_{e,a}$ and $\mathbb ET_{r,w}$ above and
$\tau\le\eta_{\rm app}/4$, this proves the load and total bounds of the
claim. Lemma~\ref{lem:pr:wheel-codegrees} and the coefficient bound give
the codegree bound $d_\Omega^{\mathcal H}(e,f)\le K_{\rm cd}/n$.

\paragraph{Interval counts.}
For each $w\in U$, the count $m_w=|\mathcal X_w^2|$ depends only on the
$2n$ variables $A_{w,a},G_{w,a}$ for $a\in V$, and changing one of them
changes at most $2d+1$ indicators $\ind_{\{I_a\in\mathcal X_w^2\}}$.
For each $w$, each $I_a$ lies in $\mathcal X_w^2$ with probability $a_w/d$ (see the proof
of Lemma~\ref{lem:interval:raw-law}), so McDiarmid's inequality (Theorem~\ref{thm:prelim:bounded-differences}) gives
$m_w=a_wn/d\pm n^{3/4}/d$ with failure probability at most
$2\exp(-n^{1/2}/(d^2(2d+1)^2))$.
Since the intervals are disjoint, $|Y_w|=dm_w$, proving
\eqref{eq:family:OH.6.1}. For fixed $v\in V$, the events $v\in E_w^{\rm end}$ depend only on the variables
$A_{w,a},G_{w,a}$ of the hub $w$, so they are independent over $w$
(Definition~\ref{def:four:local-interval-law}). Each has probability at most
$2a_w/d\le2/(cd)$, as $I_v$ and $I_{\pi^{-d}(v)}$ each lie in $\mathcal X_w^2$ with
probability $a_w/d$.
Theorem~\ref{thm:prelim:bounded-differences} with deviation $n^{3/5}$, applied to the sum
of these at most $n$ indicators, and a union bound over $v$ give
\eqref{eq:family:OH.6.2}, as $2n/(cd)+n^{3/5}\le2n/d$, with failure probability at most
$2n\exp(-2n^{1/5})$.
For each $v\in V$, the degrees $d_{G_{\rm un}}(v;I)$ and
$d_{G_{\rm un}}(v)$ are sums of independent edge indicators.
For each $w\in U$, the counts $|T_w\cap I|$ and $|T_w|$ depend on the
$3n$ variables $A_{w,a},G_{w,a},B_{w,x}$ for $a,x\in V$, and by
Lemma~\ref{lem:interval:raw-law} changing one of them changes at most
$3d+1$ indicators $\ind_{\{v\in T_w\}}$.
For a fixed $v\in V$, the indicators $\ind_{\{v\in T_w\}}$
are independent over $w$. Theorem~\ref{thm:prelim:bounded-differences}
gives each of the estimates in
\eqref{eq:preparation:ord-unassigned-counts} with failure probability at
most $2\exp(-n^{1/2}/(2(3d+1)^2))$, so all six families hold with failure
probability at most $n^{-13}$. In particular,
$\Delta(G_{\rm un}),\ \Delta(H_{\rm un}^{\rm raw}) \le2\nu n+n^{3/4}$,
as $u_w\le2\nu$, $|U|\le n$ and $D\le n$.

\paragraph{Embedding lists and common spoke neighbors.}
We apply Lemma~\ref{lem:list:raw} with the following objects and parameters.
\begin{center}
\begin{tabular}{r|cccccc}
object/parameter & $P$ & $\varnothing$ & $U$ & $w\mapsto a_w$ & $w\mapsto s$ & $\varrho s/2$\\\hline
playing the role of & $G$ & $X$ & $W$ & $q$ & $s$ & $p$
\end{tabular}

\smallskip
\begin{tabular}{r|cccc}
object/parameter & $\min\{\alpha_0,1/4\}$ & $\varrho_*s_0/4$ & $s_0/2$ & $\varrho_*/4$\\\hline
playing the role of & $\alpha_{\rm list}$ & $p_{\rm list}$ & $s_{\rm list}$ & $\kappa$
\end{tabular}
\end{center}
Here
$\varrho s/2$ is the probability that an edge of $P$ is assigned to
completion and receives a specified direction. For this application,
label color $\mathrm o_1$ represents $0$, and label colors $\mathrm o_2$
and $\bot$ both represent $\bot$. We use the color-$2$ intervals
$\mathcal X_w^2$. The lemma's $D_0$, $H_0$ and $L_w^0$ are then
$D_1^{\rm raw}$, $H_1^{\rm raw}$ and $O_w$. Its hypotheses follow from
\eqref{eq:family:OH.HP.1}, \eqref{eq:completion:ordinary-pair-feasibility},
$s\ge s_0/2$, $\varrho\ge\varrho_*$, $\varrho_*n/4\le M\le n$ and
$L_\pi>10d$. So, with probability at
least $1-n^{-20}$, every $O_w$ is $12\beta_{\rm raw}$-extending, and hence
$\beta_{\rm raw}$-extending, in $D_1^{\rm raw}$, and
\eqref{eq:list:common-indices} gives
$|N_{H_1^{\rm raw}}(x)\cap N_{H_1^{\rm raw}}(y)|\ge e^{-3}s_0^2M/8\ge
e^{-3}s_0^2\varrho_*n/32=2a_En$ for all distinct $x,y\in V$. This proves
\eqref{eq:family:ordinary-common-index}.

Let $\mathcal E_{\rm ord}$ be the intersection of $\mathcal E_{\rm comp}$
with the events used above to establish parts (i)--(iii) of this claim.
The failure probabilities for these additional events sum to at most
$n^{-12}$ for large $n$, so
$\Pr(\mathcal E_{\rm ord}^c)\le\chi+2n^{-12}\le\chi+n^{-10}$.
\end{proof}

\paragraph{Loads after deleting rim edges.}
On $\mathcal E_{\rm ord}$, Claim~\ref{clm:ordinary:event} bounds $Z_{e,a}$ and $T_{r,w}$.
Lemma~\ref{lem:pr:wheel-codegrees-deletion}, applied with
$\mathcal I^{\rm ord}_{\rm app}$, $\Omega^{\rm ord}$ and $\mathcal L_*$ playing the roles
of $\mathcal I$, $\Omega$ and $\mathcal L$, bounds their changes after deletion
by~\eqref{eq:preparation:common-deletion}, and
restricting the nonnegative weights to $\mathcal H_F$ can only decrease weighted
codegrees. Since $C_L,C_T\le C_{\rm prep}$, for every $u\ge0$ and $F\subseteq P$ with
$\Delta(F)\le un$ we have
\begin{equation}
\begin{gathered}
 Z^F_{e,a}=1\pm (\eta_{\rm app}+C_{\rm prep}u)\quad((e,a)\in\mathcal R_{\rm app}^+),\\
 T^F_{r,w}=(1-\nu)f'_{r,w} n/r\pm (\eta_{\rm app}+C_{\rm prep}u)n\quad(r\in\mathcal R_w,\ w\in U),\\
 d_{\Omega_F}^{\mathcal H_F}(e,f)\le d_\Omega^{\mathcal H}(e,f)\le K_{\rm cd}/n
 \quad(e,f\in V(\mathcal H_F),\ e\ne f).
\end{gathered}
\label{eq:preparation:ord-alteration-bounds}
\end{equation}
\subsubsection*{Packing most of the unreserved parts}
We now fix $\mathcal A$ and a permitted corrected graph $S$, find a packing of wheels
with rim edges in $S$ (Claim~\ref{clm:ordinary:packing}), and choose injections $\Psi_w$ that embed most of each unreserved
part $F_w^\circ$. The estimates of Claim~\ref{clm:ordinary:event} do not
depend on $S$, and \eqref{eq:preparation:ord-alteration-bounds} bounds
$Z^F_{e,a}$, $T^F_{r,w}$ and the weighted codegrees in $\mathcal H_F$ when
$F$ consists of the approximate-packing edges absent from $S$.
\paragraph{Fixing $\mathcal A$ and a corrected regular graph.}
Fix any outcome in $\mathcal E_{\rm ord}$.
Let $\mathcal A\subseteq\mathcal B$ be the extended subgraph supplied by
Proposition~\ref{prop:completion:ordinary-construction} on this outcome,
with rim graph $R_{\mathcal A}$ and spoke graph $H_{\mathcal A}$.
Let $A:=E_{\rm phys}(R_{\mathcal A})$ be the set of its physical edges with both endpoints in $V$.
Every edge of $A$ was assigned to completion for this class in
the initial sampling, so $A\subseteq E(S^0)$.
The rim edges and spokes of $\mathcal A$ form a simple graph on
$V(\mathcal A)$, with $|V(\mathcal A)|\le M_{\rm abs}$. Hence both $|A|$ and $\Delta(\mathcal A)$
are at most $B_{\rm abs}=4M_{\rm abs}^2$.
Fix any $S\subseteq P$ satisfying
\eqref{eq:family:OH.HP.5} and \eqref{eq:family:OH.HP.6}.
Let $R_{\rm app}:=\{\{x,y\}\in E(S):(x,y)\in E(\vec G_{\rm app})\}$.
For a physical-edge-disjoint packing $\mathcal P$ of candidate wheels with rim images
in $R_{\rm app}$ and spokes in $E(H_{\rm app}^0)\mathbin{\dot\cup} E(H_{\rm app}^K)$,
let $\mathcal P_w$ be the family of its wheels at hub $w$ and $\mathcal P_w^0$ the subfamily
of unmarked wheels, and let $a_{r,w}$ count the $r$-wheels in $\mathcal P_w^0$.
With $E_V(\mathcal P)$ and $E_U(\mathcal P)$ as in Section~\ref{subsec:preparation:shared-candidates},
the unused graphs are
\begin{equation*}
 G_{\rm rem}:=(V,R_{\rm app}\setminus E_V(\mathcal P)),\qquad
 H_{\rm rem}^j:=(V,U;E(H_{\rm app}^j)\setminus E_U(\mathcal P))
 \quad(j\in\{0,K\}).
\end{equation*}
For each $I_a\in\mathcal X_w^2$ let
\begin{equation*}
 T_{w,I_a}:=\{j:0\le j<d,\ a_j(I_a)w\in E_U(\mathcal P)\},\qquad
 q_w:=\sum_{I_a\in\mathcal X_w^2}|T_{w,I_a}|,\qquad
 q_w^{\rm miss}:=dm_w-q_w.
\end{equation*}
Here $a_j(I_a)=\pi^j(a)$, where $a_0(I_a)=a$ is the first vertex of $I_a$.
Since the $m_w=|\mathcal X_w^2|$ intervals in $\mathcal X_w^2$ are disjoint, $|Y_w|=dm_w$
and $q_w^{\rm miss}=d_{H_{\rm rem}^K}(w)$.

\begin{localclaim}\label{clm:ordinary:packing}
There is a physical-edge-disjoint packing $\mathcal P$ of wheels
represented by indices in $\mathcal I^{\rm ord}_{\rm app}$.
For each selected index $i$ and rim position $h$, we have
$e_{i,h}\in R_{\rm app}$ and $\vec e_{i,h}\in E(\vec G_{\rm app})$.
Every spoke of type $j$ in the packing lies in $H_{\rm app}^j$ for $j\in\{0,K\}$.
The packing $\mathcal P$ satisfies the following bounds.
\begin{equation}
 ra_{r,w}=(1-\nu)f'_{r,w}n\pm \lambda f'_{r,w}n
       \quad(w\in U,\ r\in\mathcal R_w),
 \label{eq:family:OH.8.2}
\end{equation}
\begin{equation}
 \Delta(G_{\rm rem})\le\lambda n,
 \label{eq:family:OH.8.3}
\end{equation}
\begin{equation}
 \Delta(H_{\rm rem}^K)\le\lambda n/4,\qquad
 q_w^{\rm miss}\le\lambda n/4\quad(w\in U),
 \label{eq:family:OH.8.4}
\end{equation}
and $\Delta(H_{\rm rem}^0)\le\lambda n$.
\end{localclaim}
\begin{proof}
\paragraph{Choosing individual wheels.}
Let $F\subseteq P$ consist of the edges of $E_{\rm phys}(\vec G_{\rm app})$ absent from $S$.
This $F$ is a set of edges of $P$ and is not related to the factors $F_w$.
These edges lie in $S^0\setminus S$, so $\Delta(F)\le\xi n$
by~\eqref{eq:family:OH.HP.5}. We use $\mathcal H_F$ and $\Omega_F$ for this $F$.
By~\eqref{eq:preparation:ord-wheel-hypergraph}, $V(\mathcal H_F)\cap E(P)=R_{\rm app}$,
and deleting $F$ removes no spoke vertex.
Every candidate has $2q_i$ distinct incidences, so every edge of
$\mathcal H_F$ has between two and $2\max\{L_{\rm ord},c\}$ vertices.
The family of vertex subsets supplied to
Lemma~\ref{lem:preparation:rounding} consists of the incidence sets
\begin{equation*}
\begin{aligned}
 S_v^R&:=\{e\in R_{\rm app}:v\in e\} &&(v\in V),\\
 S_z^0&:=\{e\in E(H_{\rm app}^0):z\in e\},&
 S_z^K&:=\{e\in E(H_{\rm app}^K):z\in e\}
 &&(z\in V\mathbin{\dot\cup} U).
\end{aligned}
\end{equation*}
For each $w\in U$ and $r\in\mathcal R_w$, let $g_{r,w}$ be the indicator of the
unmarked $r$-wheel candidates at $w$. Its total weight is $T^F_{r,w}$.
Each $S_v^R$ has size at most $6n$, and each spoke set $S_z^0,S_z^K$ has size at most $n$.
The number of hypergraph vertices, the number of sets of these three forms and the number
of functions $g_{r,w}$ are each at most $n^3$.
Set $t_{r,w}:=f'_{r,w}n/r$. We apply Lemma~\ref{lem:preparation:rounding} to $\mathcal H_F$
with the weighting $\Omega_F$, these sets and these functions, with
$2\max\{L_{\rm ord},c\}$, $C_{\rm prep}$, $L_{\rm ord}$ and $t_{r,w}$ playing the roles
of $R$, $C_{\rm cg}$, $L$ and $t_{g_{r,w}}$. The hierarchy gives
$\eta_{\rm app}+C_{\rm prep}\xi\le\min\{\eta_{\rm match},\lambda\nu/(1000L_{\rm ord}^2)\}$.
For every $e\in V(\mathcal H_F)$, the potential load satisfies
$Z^F_{e,\sigma_{\rm app}(e)}=d_{\Omega_F}^{\mathcal H_F}(e)$.
Thus~\eqref{eq:preparation:ord-alteration-bounds} with $u=\xi$ supplies the degree and
codegree bounds, and gives $T^F_{r,w}=(1-\nu)t_{r,w}\pm(\lambda/10)t_{r,w}$, where
$t_{r,w}\ge\nu n/(100L_{\rm ord}^2)$.

Let $\mathcal P$ consist of the wheels represented by the hyperedges
in the resulting matching of $\mathcal H_F$. Their physical edge sets
are pairwise disjoint. Each of these hyperedges is a realized candidate $i$ whose rim
edges avoid $E(F)$. Hence every rim edge $e_{i,h}$ of $i$ lies in $R_{\rm app}$ and
satisfies $\vec e_{i,h}\in E(\vec G_{\rm app})$, and every spoke of $i$ of type $j$ lies
in $H_{\rm app}^j$. The matching bound for $g_{r,w}$ gives
\eqref{eq:family:OH.8.2} and, since $\lambda<\nu/2$,
$a_{r,w}<t_{r,w}$. Moreover,
$\sum_{r\in\mathcal R_w}r|a_{r,w}-(1-\nu)t_{r,w}|
\le\lambda n\sum_{r\in\mathcal R_w}f'_{r,w}\le\lambda n$.
For each $z\in V\cup U$ and $j\in\{0,K\}$, the uncovered vertices of $S_z^j$ are
the unused spokes of $H_{\rm app}^j$ at $z$. Their number is at most $\lambda n/(10d)$,
which gives \eqref{eq:family:OH.8.4}, as $q_w^{\rm miss}=d_{H_{\rm rem}^K}(w)$, and
$\Delta(H_{\rm rem}^0)\le\lambda n$. For $v\in V$, the number of uncovered vertices in
$S_v^R$ is $d_{G_{\rm rem}}(v)$, which is at most $\lambda n$. This
gives~\eqref{eq:family:OH.8.3}.
\end{proof}

Fix the packing $\mathcal P$ supplied by Claim~\ref{clm:ordinary:packing}.

\paragraph{Supplying paths for the sampled intervals.}
Let $w\in U$. If $a_w=0$, there are no intervals at $w$ to which a path must be assigned.
Otherwise $\ell_w\ge\nu/100$, and the cycles of $F_w$ longer than
$L_{\rm ord}$ contain $\ell_w n$ vertices in total.
Since $5/(cd+5)+cd/L_{\rm ord}\le\nu/2$ by the hierarchy,
the block count following Lemma~\ref{lem:reconstruction:reserved-paths}, applied to these
cycles with $L_{\rm ord}$ playing the role of $L$, gives at least $(1-\nu/2)\ell_w n/(cd)$
blocks.
By \eqref{eq:family:OH.6.1} and $a_w=(1-\nu)\ell_w/c$, there are at most
$(1-\nu)\ell_w n/(cd)+n^{3/4}/d$ intervals. The difference is at least
$\nu^2n/(200cd)-n^{3/4}/d>0$ for sufficiently large $n$.
Lemma~\ref{lem:reconstruction:reserved-paths}, applied with $F_w$, these cycles and $m_w$ playing
the roles of $F$, $C_1,\ldots,C_k$ and $m$, therefore gives one length-$cd$ path for each of the $m_w$ intervals,
such that the paths remain vertex-disjoint after extending each by two edges at both ends.
Let $\mathcal P_{2,w}$ be the family of these paths, and let
$\theta_{2,w}:\mathcal P_{2,w}\to\mathcal X_w^2$ be a bijection.

\paragraph{The partial embeddings.}
By \eqref{eq:family:OH.8.2} and $\lambda<\nu/2$, for each $r\in\mathcal R_w$ the number
$a_{r,w}$ of unmarked $r$-wheels of $\mathcal P$ at $w$ is less than the number
$f'_{r,w}n/r$ of cycle components of $F_w$ of length $r$ outside $\mathcal C_w$.
Hence the packed unmarked wheels can be assigned
injectively to unreserved cycle components of their lengths. We choose such a
length-preserving assignment
$\kappa_w:\mathcal P_w^0\to\operatorname{Comp}(F_w)\setminus\mathcal C_w$. These lengths and $r_*$ are
at most $L_{\rm ord}$, whereas the paths lie in cycles longer than $L_{\rm ord}$.
Thus $\mathcal D_w:=\mathcal C_w\cup\operatorname{im}(\kappa_w)$
avoids the paths.
We use \eqref{eq:images:residual-domains} with $\mathcal P_{1,w}:=\varnothing$,
$\mathcal I_{1,w}:=\varnothing$, $\mathcal I_{2,w}:=\mathcal X_w^2$, this $\mathcal D_w$,
the families $\mathcal P_{2,w}$ with the bijections $\theta_{2,w}$ and the sets $T_{w,I_a}$ above
to define $Q_w,A_w^0$ and the family $\mathcal P_{2,w}^{\rm sel}$ of maximal selected subpaths.
Set $h_w:=|\mathcal P_{2,w}^{\rm sel}|$, and let $X_w$ be as in
Lemma~\ref{lem:images:residual-prescriptions}.

Every type-$0$ spoke $xw$ of $\mathcal P$ has $x\in B_w^{(2)}$, so
\eqref{eq:family:OH.3.7} gives $x\notin I_a\cup\{\pi^d(a)\}$ for
each $I_a\in\mathcal X_w^2$. As the type-$K$ spokes of $\mathcal P$ at $w$ lie in
$H_{\rm app}^K$, their rim endpoints form the set $\bigcup_{I_a\in\mathcal X_w^2}\{a_j(I_a):j\in T_{w,I_a}\}$,
as Lemma~\ref{lem:images:residual-prescriptions} requires.
The intervals in $\mathcal X_w^2$ satisfy \eqref{eq:interval:extended-disjointness}. As every
cycle of $\pi$ is longer than $10d$, the vertices $a_0(I_a),\ldots,a_d(I_a)$ are distinct
for each $I_a\in\mathcal X_w^2$.
Thus Lemma~\ref{lem:images:residual-prescriptions} gives injections $\Psi_w:X_w\to V$
with all the image properties of that lemma. In particular, each $\Psi_w$
extends the prescribed junction images. For $I_a\in\mathcal X_w^2$ and
$j\in T_{w,I_a}$, it maps segment $j$ of $\theta_{2,w}^{-1}(I_a)$ in order onto
$R_{w,a_j(I_a)}$. For $W\in\mathcal P_w^0$, it maps $\kappa_w(W)$ in cyclic
order onto $C_W$.
By Lemma~\ref{lem:images:residual-structure}, $E(Q_w[A_w^0])=\varnothing$, and each component of
$Q_w$ is a directed path, an isolated vertex or a directed cycle
of length at least three. Let $\psi_w:=\Psi_w|_{A_w^0}$.

By \eqref{eq:images:occupied-intervals}, $\Psi_w(X_w)$ contains
$Y_w\cup E_w^+$, including the vertices of $Y_w$ whose marked spokes were not selected.
Every other image is the rim endpoint of a used type-$0$ spoke at $w$ and hence belongs
to $B_w^{(2)}$. Thus $\Psi_w(X_w)\cap O_w=\varnothing$ by \eqref{eq:family:OH.3.7}.
\subsubsection*{Embedding the rest of the unreserved parts}
We keep the packing $\mathcal P$ and the partial embeddings $\Psi_w$ fixed above.
Let $Z_w^{\rm occ}:=\Psi_w(X_w)$, including the prescribed images.
For $w\in J$, let
\begin{equation}
 Z_w^*:=I\setminus(O_w\cup Z_w^{\rm occ}).
 \label{eq:family:OH.9.1}
\end{equation}
Let $P_0:=S-E_V(\mathcal P)$ be the graph of unused rim edges after the approximate packing. Define the simple graph $F_{\rm bad}$ on $V$ by
\begin{equation*}
E(F_{\rm bad}):=
\bigl(E(P_0[I])\setminus E(G_1[I])\bigr)
\ \cup\ \{xy\in E(P_0):\operatorname{dist}_\pi(x,y)\le3d\}.
\end{equation*}
Let $Z_w^{\rm req}:=Z_w^*$ for $w\in J$ and $Z_w^{\rm req}:=\varnothing$ otherwise.
Since $\mathcal A\subseteq\mathcal B$, the spoke graph $H_{\mathcal A}$ of $\mathcal A$
satisfies $N_{H_{\mathcal A}}(w)\subseteq O_w$ for every $w\in U$.

The embeddings of the unreserved parts $F_w^\circ$ must use every edge of
$F_{\rm bad}$ and no edge of $G_1[I]$, so that the unused rim graph on $I$ is
$G_1[I]$ and no unused edge has endpoints at $\pi$-distance at most $3d$.
At each $w\in J$ they must use every vertex of $Z_w^*$ while avoiding $O_w\cap I$.
This leaves exactly $O_w\cap I$ as the spoke neighbors of $w$ in $I$.
Lemma~\ref{lem:new:prescribed-edge-assignment} splits $E(F_{\rm bad})$ into
matchings $M_w$ at hubs $w\notin J$,
Lemma~\ref{lem:new:prescribed-positions} prescribes these matchings and the
sets $Z_w^{\rm req}$ as images of edges and vertices of $Q_w$, and
Lemma~\ref{lem:new:prescribed-embedding} embeds the rest of $Q_w$ greedily.
As in the greedy embedding of Keevash and
Staden~\cite[Section~9.2]{KeevashStaden2022}, the edges chosen greedily lie in the
random completion subgraph, the free images are completion spoke neighbors of the
hub, some images are prescribed, and repeated free images are capped (here
by Lemma~\ref{lem:new:prescribed-embedding}). New here are the avoidance of $\mathcal A$ and the prescriptions forced by $I\cup J$ and by unused edges whose endpoints are at $\pi$-distance at most $3d$.
\begin{localclaim}\label{clm:ordinary:embedding}
There exist an orientation $\vec S$ of $S$ and, for each $w\in U$,
a matching $M_w\subseteq\vec S$, a set $A_w$ with
$A_w^0\subseteq A_w\subseteq V(Q_w)$, and an embedding
$\Phi_w:Q_w\to\vec S$ with the following properties.
\begin{enumerate}[label=\textup{(\roman*)}]
\item \emph{Compatible prescribed images.}
Each $\Phi_w$ extends $\psi_w$ on $A_w^0$, and
\begin{equation*}
 \Phi_w(A_w)=\psi_w(A_w^0)\mathbin{\dot\cup}\partial M_w\mathbin{\dot\cup} Z_w^{\rm req},
 \qquad E(\Phi_w(Q_w[A_w]))=E(M_w).
\end{equation*}
For each $w\in U$, the free images satisfy
$\Phi_w(V(Q_w)\setminus A_w)\subseteq O_w\setminus I$.
The union of $\Phi_w$ with the partial embedding $\Psi_w$ fixed above is an embedding
$\widehat\Phi_w:F_w^\circ\to\vec S$. These embeddings satisfy
\begin{equation*}
 E_{\rm phys}(\widehat\Phi_w(F_w^\circ))\cap
 E_{\rm phys}(\widehat\Phi_{w'}(F_{w'}^\circ))=\varnothing
 \quad(w\ne w').
\end{equation*}
\item \emph{Required edges, coverage of $Z_w^*$ for $w\in J$, and absorber avoidance.}
We have $\Delta(F_{\rm bad})\le2(\nu\epsilon+\lambda)n+8d$ and
\begin{equation*}
\begin{gathered}
 E(F_{\rm bad})=\mathop{\dot\bigcup}_{w\in U}E_{\rm phys}(M_w),
 \qquad M_w=\varnothing\quad(w\in J),\\
 E(F_{\rm bad})\subseteq\bigcup_w E_{\rm phys}(\Phi_w(Q_w)),\qquad
 Z_w^*\subseteq\Phi_w(V(Q_w))\quad(w\in J),\\
 E_{\rm phys}(\widehat\Phi_w(F_w^\circ))\cap E_{\rm phys}(R_{\mathcal A})=\varnothing,
 \qquad \widehat\Phi_w(V(F_w^\circ))\cap N_{H_{\mathcal A}}(w)=\varnothing.
\end{gathered}
\end{equation*}
\item \emph{Maximum degree of $F_{\rm small}$ and number of free uses of each vertex.}
For $F_{\rm small}:=(V,\bigcup_w E_{\rm phys}(\Phi_w(Q_w)))$,
\begin{equation}
 \Delta(F_{\rm small})\le5\sqrt{10\nu}\,n.
 \label{eq:family:OH.10.6}
\end{equation}
Moreover,
\begin{equation}
 |\{(w,x):w\in U,\ x\in V(Q_w)\setminus A_w,\ \Phi_w(x)=v\}|
 \le\sqrt{10\nu}\,n+1\quad(v\in V).
 \label{eq:family:OH.10.7}
\end{equation}
\end{enumerate}
Finally, $|V(Q_w)|\le10\nu n$ for every $w\in U$.
\end{localclaim}
\begin{proof}
\paragraph{The subgraphs $Q_w$ still to be embedded.}
We first show that
\begin{equation}
 \nu n/4\le |V(Q_w)|\le10\nu n\quad(w\in U),
 \label{eq:family:OH.8.9}
\end{equation}
\begin{equation}
 |\{w\in U:v\in\psi_w(A_w^0)\}|\le2n/d+2\lambda n\quad(v\in V),
 \label{eq:family:OH.8.10}
\end{equation}
\begin{equation}
 |A_w^0|\le2n/d+\lambda n\quad(w\in U).
 \label{eq:family:OH.8.6}
\end{equation}
In Lemma~\ref{lem:images:residual-structure} we have $m_1=0$, $m_2=m_w$, $q=q_w$, $h=h_w$
and $b^{\rm miss}=q_w^{\rm miss}$, and
$|V(\bigcup\mathcal D_w)|=|V(\bigcup\mathcal C_w)|+\sum_r ra_{r,w}=sn+\sum_r ra_{r,w}$.
Equation~\eqref{eq:images:remainder-counts} gives
$|V(Q_w)|=n-sn-cq_w+h_w-\sum_r r a_{r,w}$, $|A_w^0|=m_w+q_w^{\rm miss}+h_w$
and $e(Q_w)=|V(Q_w)|-h_w\ge|V(Q_w)|-|A_w^0|$.
By~\eqref{eq:images:partial-count-bounds}, \eqref{eq:family:OH.6.1},
\eqref{eq:family:OH.8.4} and $a_w\le1/c$, we have $|A_w^0|\le2m_w+2q_w^{\rm miss}\le2n/d+\lambda n$,
proving~\eqref{eq:family:OH.8.6}.
By~\eqref{eq:family:OH.8.2},
$\sum_{r\in\mathcal R_w}|ra_{r,w}-(1-\nu)f'_{r,w}n|
\le\lambda n\sum_{r\in\mathcal R_w}f'_{r,w}\le\lambda n$.
By~\eqref{eq:images:full-selection-comparison}, \eqref{eq:family:OH.6.1}, this bound
and the identity
$u_w=1-s-ca_w-(1-\nu)\sum_{r\in\mathcal R_w} f'_{r,w}$, we have
$|V(Q_w)\setminus A_w^0|=(u_w-a_w/d)n+(c-1)q_w^{\rm miss}\pm(\lambda n+(c+1/d)n^{3/4})$.
Since $\nu/2\le u_w\le2\nu$, $a_w\le1/c$ and
$q_w^{\rm miss}\le\lambda n/4$, this, \eqref{eq:family:OH.8.6} and the hierarchy give
\eqref{eq:family:OH.8.9}.

For the sets $E_w^{\rm end}$ in
Lemma~\ref{lem:images:residual-prescriptions},
\eqref{eq:family:OH.6.2} gives
$|\{w:v\in E_w^{\rm end}\}|\le2n/d$.
A vertex $v$ lies in $B_w^{\rm miss}$ exactly when $vw\in E(H_{\rm rem}^K)$, so
\eqref{eq:family:OH.8.4} gives
$|\{w\in U:v\in B_w^{\rm miss}\}|\le\lambda n/4$ for every $v\in V$. Equation~\eqref{eq:images:multiplicity}
therefore gives $|\{w:v\in\psi_w(A_w^0)\}|\le2n/d+\lambda n/2 \le2n/d+2\lambda n$. This proves
\eqref{eq:family:OH.8.10}.

\paragraph{Unused vertex images in $I$.}
By Lemma~\ref{lem:images:residual-prescriptions} and
\eqref{eq:images:occupied-intervals}, $Z_w^{\rm occ}$ contains every vertex of
$Y_w$ and the rim endpoint of every spoke of $\mathcal P$ at $w$.
Thus $Z_w^*\subseteq(T_w\cap I)\cup N_{H_{\rm rem}^0}(w)$.
This inclusion, \eqref{eq:preparation:ord-unassigned-counts} and
$\Delta(H_{\rm rem}^0)\le\lambda n$ give
\begin{equation}
|Z_w^*|\le2\nu|I|+\lambda n+n^{3/4},
\label{eq:family:OH.9.2}
\end{equation}
\begin{equation}
|\{w\in J:v\in Z_w^*\}|
\le2\nu|J|+\lambda n+n^{3/4}.
\label{eq:family:OH.9.3}
\end{equation}

\paragraph{Required physical edges.}

Recall from Section~\ref{gls:shortest-permutation-cycle-and-separation-graph:separation-graph} that $F_{\pi,\le3d+2}$ joins the
pairs of vertices at $\pi$-distance at most $3d+2$, so $\Delta(F_{\pi,\le3d+2})\le6d+4$.
Since $S[I]=S^0[I]$, we can classify each edge of $S[I]$ by its state in the
initial sample. Every edge of $P_0[I]-G_1[I]$ outside $F_{\pi,\le3d+2}$ therefore
lies in $E(G_{\rm un})$ or $E(G_{\rm rem})$, because a completion edge outside
$F_{\pi,\le3d+2}$ lies in $G_1$ and an unused approximate-packing edge outside
$F_{\pi,\le3d+2}$ lies in $G_{\rm rem}$.
Every $xy\in E(P_0)$ with $\operatorname{dist}_\pi(x,y)\le3d$ belongs to $E(F_{\pi,\le3d+2})$.
Consequently $E(F_{\rm bad})\subseteq E(G_{\rm un}[I])\cup E(G_{\rm rem}[I])\cup E(F_{\pi,\le3d+2})$. By
\eqref{eq:preparation:ord-unassigned-counts},
\eqref{eq:family:OH.3.5} and \eqref{eq:family:OH.8.3},
$\Delta(G_{\rm un}[I])\le2\nu|I|+n^{3/4}$ and
$\Delta(G_{\rm rem})\le\lambda n$.
For sufficiently large $n$ we have $n^{3/4}\le\lambda n$.
Using $|I|\le\epsilon n$ for the edges inside $I$, and $\Delta(F_{\pi,\le3d+2})\le6d+4$
and $e(F_{\pi,\le3d+2})\le(6d+4)n/2$ for the other edges, we obtain
\begin{equation}
\Delta(F_{\rm bad})
\le2(\nu\epsilon+\lambda)n+8d
\le C_0(\nu\epsilon+\lambda)n+C_0d,
\label{eq:family:OH.9.5}
\end{equation}
\begin{equation}
e(F_{\rm bad})
\le(\nu\epsilon^2+\lambda\epsilon)n^2+4dn
\le C_0(\nu\epsilon^2+\lambda\epsilon)n^2+C_0dn.
\label{eq:family:OH.9.6}
\end{equation}

Every edge of $E_{\rm phys}(R_{\mathcal A})\subseteq E(G_1)$ has endpoints at
$\pi$-distance greater than $3d$, and none has both endpoints in $I$.
Thus neither set in the definition of $E(F_{\rm bad})$ contains a rim
edge of $\mathcal A$. All edges of $F_{\rm bad}$ are still unused.

\paragraph{Assigning the required edges.}
Choosing $S$ leaves the sampled spokes of $H_1^{\rm raw}$ unchanged. Thus
\eqref{eq:family:ordinary-common-index} from Claim~\ref{clm:ordinary:event}
applies to the lists below.
We apply Lemma~\ref{lem:new:prescribed-edge-assignment} with $F_{\rm bad}$,
$U\setminus J$, $a_E$, $a_E/16$, the lists
$(U\setminus J)\cap N_{H_1^{\rm raw}}(x)\cap N_{H_1^{\rm raw}}(y)$ and the forbidden sets
$(U\setminus J)\cap N_{H_{\mathcal A}}(v)$ playing the roles of $M$, $W$, $a$, $b$,
$\mathcal L(xy)$ and $\mathcal B(v)$. The lists have size at least
$2a_En-|J|\ge a_En$, and the forbidden sets have size at most
$\Delta(\mathcal A)\le B_{\rm abs}\le a_En/16$, by the hierarchy. These bounds and
$\Delta(F_{\rm bad})\le a_En/16$, which follows from
\eqref{eq:family:OH.9.5} and the hierarchy, verify its hypotheses. The lemma partitions $E(F_{\rm bad})$ into
matchings $M_w$ for $w\in U\setminus J$, each with at most
\begin{equation}
 \left\lceil\frac{4e(F_{\rm bad})}{a_En}\right\rceil
 \le\frac{4e(F_{\rm bad})}{a_En}+1
 \label{eq:family:OH.9.7}
\end{equation}
edges. We set $M_w:=\varnothing$ for $w\in J$.

\paragraph{Permitted images of the free vertices.}
Let $D_1$ be the subgraph of $D_1^{\rm raw}$ with
$E(D_1):=\{x\to y\in E(D_1^{\rm raw}):xy\in E(S)\}$.
For each hub $w\in U$, let
\begin{equation*}
 \mathcal L_w:=O_w\setminus(I\cup N_{H_{\mathcal A}}(w)).
\end{equation*}
Since $D_1$ inherits its directions from $D_1^{\rm raw}$ and
$\Delta(S\triangle S^0)\le\xi n$, we have
$|N_{D_1^{\rm raw}}^{\pm}(v)\setminus N_{D_1}^{\pm}(v)|\le\xi n$
for every $v\in V$.
By Claim~\ref{clm:ordinary:event}, every $O_w$ is $\beta_{\rm raw}$-extending in
$D_1^{\rm raw}$. Lemma~\ref{lem:lists:deletion-bound}, with $D_1^{\rm raw}$, $D_1$,
$O_w$, $\mathcal L_w$, $\beta_{\rm raw}$, $\epsilon n+B_{\rm abs}$ and $\xi n$
playing the roles of $D_0$, $D_1$, $O$, $L$, $\beta$, $z$ and $t$, shows that every $\mathcal L_w$ is
$\beta_E$-extending in $D_1$, since
$|O_w\setminus\mathcal L_w|\le|I|+B_{\rm abs}$ and
$\beta_{\rm raw}-\epsilon-B_{\rm abs}/n-2\xi\ge\beta_E$ by the hierarchy.
The physical edges of $D_1$ lie in $G_1$. As no edge is assigned both to
completion and to approximate packing, none of them is a rim edge of $\mathcal P$.
Since $\mathcal L_w\subseteq O_w$ and $\Psi_w(X_w)\cap O_w=\varnothing$, we have
$\mathcal L_w\cap\Psi_w(X_w)=\varnothing$.
We orient $S$ to agree with $D_1$ on its edges, with $\vec G_{\rm app}$ on the
rim edges of the wheels of $\mathcal P$, and arbitrarily on the remaining
edges. As the first two edge sets are disjoint, this gives an orientation
$\vec S$ of $S$. We orient the edges of each $M_w$ as in $\vec S$.

\paragraph{Completing the embedding.}
By \eqref{eq:family:OH.8.6}, \eqref{eq:family:OH.9.2},
\eqref{eq:family:OH.9.6}, \eqref{eq:family:OH.9.7} and \eqref{eq:family:OH.8.9},
the hierarchy gives
\begin{equation}
8|A_w^0|+8e(M_w)+4|Z_w^{\rm req}|+10
<\nu n/4\le |V(Q_w)|.
\label{eq:family:OH.10.4}
\end{equation}
The lower bound $\nu n/4$, which comes from $u_w\ge\nu/2$, provides the
room for these prescriptions.
Since $\partial M_w\subseteq O_w$ by the choice of the lists for $F_{\rm bad}$,
the identity $\Psi_w(X_w)\cap O_w=\varnothing$ and \eqref{eq:family:OH.9.1} give
$(\partial M_w\cup Z_w^{\rm req})\cap\Psi_w(X_w)=\varnothing$.
Since $M_w=\varnothing$ for $w\in J$ and $Z_w^{\rm req}=\varnothing$ for
$w\in U\setminus J$, the three sets in
$P_w:=\psi_w(A_w^0)\mathbin{\dot\cup}\partial M_w
\mathbin{\dot\cup}Z_w^{\rm req}$ are disjoint. For each $v\in V$, the number of hubs $w$ with $v\in P_w$ satisfies
\begin{equation}
 |\{w\in U:v\in P_w\}|\le C_0(n/d+\lambda n)
       +C_0(\nu\epsilon+\lambda)n+\Delta(F_{\rm bad})
       \le10\nu n.
 \label{eq:family:ordinary-augmented-occurrences}
\end{equation}
Equations~\eqref{eq:family:OH.8.10} and~\eqref{eq:family:OH.9.3}
bound the numbers of hubs $w$ with
$v\in\psi_w(A_w^0)$ and $v\in Z_w^{\rm req}$, respectively.
Since the matchings $M_w$ partition $E(F_{\rm bad})$, at most
$d_{F_{\rm bad}}(v)$ hubs satisfy $v\in\partial M_w$.
The last inequality follows from \eqref{eq:family:OH.9.5} and the hierarchy.

For each $w$, we apply Lemma~\ref{lem:new:prescribed-positions} with $Q_w$,
$A_w^0$, $V$, $\psi_w$, $M_w$ and $Z_w^{\rm req}$ playing the roles of $Q$, $A_0$,
$X$, $\psi$, $M$ and $Z$. Besides Lemmas~\ref{lem:images:residual-structure}
and~\ref{lem:images:residual-prescriptions}, its hypotheses use
\eqref{eq:family:OH.10.4}, which gives \eqref{eq:new:late:S6}, and the
disjointness of the three target sets. The lemma gives
$A_w\supseteq A_w^0$ and an injection $\psi'_w$ extending $\psi_w$, with
$\psi'_w(A_w)=P_w$ and $E(\psi'_w(Q_w[A_w]))=E(M_w)$.
We then apply Lemma~\ref{lem:new:prescribed-embedding} with $10\nu$, $\beta_E$,
$D_1$, $\vec S$, $U$, $\mathcal L_w$ and $\psi'_w$ playing the roles of $\delta$,
$\beta$, $D$, $D^*$, $W$, $L_w$ and $\phi_w$, and with $(V,E_{\rm phys}(R_{\mathcal A}))$ as
the graph that new edges must avoid. Besides the hierarchy and the facts
above, its hypotheses use \eqref{eq:family:OH.8.9},
$\Delta((V,E_{\rm phys}(R_{\mathcal A})))\le B_{\rm abs}\le10\nu n$,
\eqref{eq:family:ordinary-augmented-occurrences} and the fact that the
prescribed edge images are the pairwise edge-disjoint matchings $M_w$.
Denote the embeddings given by the lemma by $\Phi_w$.
Their edge images cover $F_{\rm bad}$, and
$Z_w^{\rm req}\subseteq\Phi_w(V(Q_w))$ for every $w\in U$.

By \eqref{eq:images:occupied-intervals},
$X_w\cap V(Q_w)=A_w^0$, where $\Phi_w$ and $\Psi_w$ agree.
The added prescribed images and the free images in $\mathcal L_w$ avoid
$\Psi_w(X_w)$, so $\widehat\Phi_w:=\Phi_w\cup\Psi_w$ is injective on $V(F_w^\circ)$.
The selected subpaths, assigned cycle components and $Q_w$ partition
$E(F_w^\circ)$, and their vertex sets cover $V(F_w^\circ)$, so $\widehat\Phi_w$
embeds $F_w^\circ$ in $\vec S$. The embeddings for distinct $w$ have disjoint
physical edge images: the wheels of $\mathcal P$ are physical-edge-disjoint
(Claim~\ref{clm:ordinary:packing}), the edge images of the $\Phi_w$ are
physical-edge-disjoint by Lemma~\ref{lem:new:prescribed-embedding}(ii), and the
$\Phi_w$ use only edges of $F_{\rm bad}\subseteq P_0$ and of $D_1$, which are not
rim edges of $\mathcal P$.

The packing uses only edges assigned to approximate packing, whereas $A$
consists of edges assigned to completion. The matchings $M_w$ avoid
$E_{\rm phys}(R_{\mathcal A})$, as $F_{\rm bad}$ does, and the other edges of $\Phi_w(Q_w)$ avoid it by
Lemma~\ref{lem:new:prescribed-embedding}(ii). Thus
$E_{\rm phys}(\widehat\Phi_w(F_w^\circ))\cap E_{\rm phys}(R_{\mathcal A})=\varnothing$.
The images $\Psi_w(X_w)\supseteq\psi_w(A_w^0)$ and $Z_w^{\rm req}$ avoid
$O_w\supseteq N_{H_{\mathcal A}}(w)$, by the identity $\Psi_w(X_w)\cap O_w=\varnothing$ and
\eqref{eq:family:OH.9.1}, and $\partial M_w$ and the free images avoid
$N_{H_{\mathcal A}}(w)$ by the forbidden sets and the definition of $\mathcal L_w$,
respectively.
Thus $\widehat\Phi_w(V(F_w^\circ))\cap N_{H_{\mathcal A}}(w)=\varnothing$.
The free images and new edges satisfy
\begin{equation*}
 \Phi_w(V(Q_w)\setminus A_w) \subseteq O_w\setminus(I\cup N_{H_{\mathcal A}}(w)),\qquad E(\Phi_w(Q_w))\setminus E(M_w)\subseteq E(D_1).
\end{equation*}
The lemma bounds the maximum degree of $F_{\rm small}$ and the number of free uses of each vertex as in
\eqref{eq:family:OH.10.6} and~\eqref{eq:family:OH.10.7}.
\end{proof}
\subsubsection*{The residual graph and completion}
Claim~\ref{clm:ordinary:residual} shows that the unused edges and spokes form a
completion host that satisfies the conditions of
Proposition~\ref{prop:completion:ordinary-construction}. Let
\begin{equation*}
 R:=S-\bigcup_{w\in U}E_{\rm phys}(\widehat\Phi_w(F_w^\circ)),\qquad
 H:=\{vw:v\in V\setminus\widehat\Phi_w(V(F_w^\circ)),\ w\in U\},
 \quad\mathcal R:=(R,H).
\end{equation*}
\begin{localclaim}\label{clm:ordinary:residual}
The residual graph satisfies
\begin{equation*}
d_H(w)=r_*k_*\quad(w\in U),\qquad
 d_R(v)=2d_H(v)\quad(v\in V).
\end{equation*}
The degree identities above show that $\mathcal R$ is ordinary $r_*$-wheel-divisible.
Every edge $xy$ of $R$ satisfies $\operatorname{dist}_\pi(x,y)>3d$,
so $R\subseteq P_{\rm el}$. Moreover,
\begin{equation*}
 \mathcal A\subseteq\mathcal R,
 \qquad\mathcal R[I\cup J]=\mathcal B[I\cup J].
\end{equation*}
We also have
$\Delta_*\bigl((\mathcal R-\mathcal A)\triangle\mathcal B\bigr)\le2t_{\rm prep}n$,
where $\Delta_*$ is the maximum degree of the union of the rim and spoke graphs
of the symmetric difference.
\end{localclaim}
\begin{proof}
\paragraph{Degree identities.}
The unreserved part $F_w^\circ$ consists of $n-r_*k_*$ vertices in whole
cycle components, and $\widehat\Phi_w$ is injective. Hence $d_H(w)=r_*k_*$ for $w\in U$.
Let $m_{\rm comp}(v)$ count the hubs $w$ for which $v\in\widehat\Phi_w(V(F_w^\circ))$.
Each $\widehat\Phi_w(F_w^\circ)$ is a vertex-disjoint union of cycles, these images
have pairwise disjoint physical edge sets, and $S$ is $2M$-regular, so
$d_R(v)=2M-2m_{\rm comp}(v)=2d_H(v)$.

\paragraph{Separation, the protected graph and $\mathcal A$.}
An edge of $S$ whose endpoints have $\pi$-distance at most $3d$ is not a rim edge of
$\mathcal P$, by \eqref{eq:family:OH.4.1}. It therefore lies in $P_0$ and in
$F_{\rm bad}$, and it is used by the embeddings $\Phi_w$
(Claim~\ref{clm:ordinary:embedding}). Hence $R\subseteq P_{\rm el}$.
Since $S[I]=S^0[I]$, we have $G_1[I]\subseteq S[I]$.
The approximate packing uses only physical rim edges of $\vec G_{\rm app}$,
and these avoid $E(G_1)$. The prescribed matching edges belong to
$F_{\rm bad}$ and avoid $E(G_1[I])$. Every other edge of $\Phi_w(Q_w)$
has an endpoint in $\Phi_w(V(Q_w)\setminus A_w)$, which lies outside $I$
by Claim~\ref{clm:ordinary:embedding}.
Thus no edge of $G_1[I]$ is used.
Conversely, every edge of $E(P_0[I])\setminus E(G_1[I])\subseteq E(F_{\rm bad})$
is used. Thus $R[I]=G_1[I]$.
For $w\in J$, we have $M_w=\varnothing$. The sets $\Psi_w(X_w)$ and $Z_w^*$ avoid $O_w$,
and every free image lies outside $I$. Since every vertex of
$I\setminus O_w$ is in $Z_w^{\rm occ}\cup Z_w^*$, it follows that
$N_H(w)\cap I=O_w\cap I$. Therefore
$\mathcal R[I\cup J]=\mathcal B[I\cup J]$.
By Claim~\ref{clm:ordinary:embedding},
$E_{\rm phys}(\widehat\Phi_w(F_w^\circ))\cap E_{\rm phys}(R_{\mathcal A})=\varnothing$ and
$\widehat\Phi_w(V(F_w^\circ))\cap N_{H_{\mathcal A}}(w)=\varnothing$ for every $w\in U$.
Since $A\subseteq E(S)$, it follows that $\mathcal A\subseteq\mathcal R$.

\paragraph{Changes in rim and spoke incidences.}
Let $E_{\triangle}^R:=E(R)\triangle E(G_1)$ and
$E_{\triangle}^H:=E(H)\triangle E(H_1^{\rm raw})$ be the rim and spoke differences
between $\mathcal R$ and $\mathcal B$, before removing $\mathcal A$.

The approximate packing uses no edge of $G_1$, and the edges used to embed
the graphs $Q_w$ form $F_{\rm small}$. Classifying an edge of
$E_{\triangle}^R$ by its original sampling state therefore gives
\begin{equation*}
 E_{\triangle}^R\subseteq E(S\triangle S^0)\cup E(F_{\rm small})
       \cup E(G_{\rm un})\cup E(G_{\rm rem})\cup E(F_{\pi,\le3d+2}),
\end{equation*}
since $F_{\pi,\le3d+2}$ contains every edge initially assigned to
completion or approximate packing for this class but excluded from $G_1$ or the
underlying graph of $\vec G_{\rm app}$ by the corresponding distance
condition. As $\Delta(F_{\pi,\le3d+2})\le6d+4$, we obtain
\begin{equation}
 \Delta(E_{\triangle}^R)\le\xi n+5\sqrt{10\nu}\,n
                +(2\nu+\lambda)n+n^{3/4}+6d+4.
 \label{eq:family:OH.12.1}
\end{equation}

If $vw\in E(H)\setminus E(H_1^{\rm raw})$, then $v\notin O_w$, and $v\notin Y_w$
by \eqref{eq:images:occupied-intervals}. If moreover $v\notin T_w$, then
$v\in B_w^{(2)}$, and the packing left the spoke $vw$ unused, since otherwise its
rim endpoint $v$ would lie in $\Psi_w(X_w)$. Hence either $v\in T_w$ or
$vw\in E(H_{\rm app}^0)\setminus E_U(\mathcal P)$. The graph with edge set
$\{vw:w\in U,\ v\in T_w\}\cup
\bigl(E(H_{\rm app}^0)\setminus E_U(\mathcal P)\bigr)$ has maximum
degree at most $(2\nu+\lambda)n+n^{3/4}$ by
\eqref{eq:preparation:ord-unassigned-counts} and
Claim~\ref{clm:ordinary:packing}.
If $vw\in E(H_1^{\rm raw})\setminus E(H)$, then $v\in O_w$ is used by
$\widehat\Phi_w$ but not by $\Psi_w$, as $\Psi_w(X_w)\cap O_w=\varnothing$, so
$v\in\Phi_w(V(Q_w))$.
At each hub $w$, at most $|V(Q_w)|\le10\nu n$ vertices of $Q_w$ are embedded,
by Claim~\ref{clm:ordinary:embedding}.
At each vertex $v$, the assigned matching endpoints contribute at most
$\Delta(F_{\rm bad})$, and the free images contribute at most
$\sqrt{10\nu}\,n+1$ by \eqref{eq:family:OH.10.7}.
The other prescribed images lie in $\psi_w(A_w^0)\cup Z_w^{\rm req}$,
which is disjoint from $O_w$. Thus
\begin{equation}
 \Delta(E_{\triangle}^H)
 \le(2\nu+\lambda)n+n^{3/4}
 +\max\{10\nu n,\Delta(F_{\rm bad})+\sqrt{10\nu}\,n+1\}.
 \label{eq:family:OH.12.2}
\end{equation}

Adding \eqref{eq:family:OH.12.1} and \eqref{eq:family:OH.12.2}
bounds the total rim and spoke degree at each vertex. By the bound on
$\Delta(F_{\rm bad})$ in Claim~\ref{clm:ordinary:embedding} and
\eqref{eq:family:OH.10.6}--\eqref{eq:family:OH.10.7}, there is
$C_*=C_*(c,C_0)$, independent of $\nu,d,L_{\rm ord},\lambda,\xi$,
such that
\begin{equation*}
\Delta(E_{\triangle}^R\cup E_{\triangle}^H)
\le C_*\bigl(\sqrt\nu+\lambda+\xi+1/d\bigr)n
+O_c(d)+o(n).
\end{equation*}
The hierarchy and the bounded size of $\mathcal A$ give, for
sufficiently large $n$,
\begin{equation*}
 \Delta_*\bigl((\mathcal R-\mathcal A)\triangle\mathcal B\bigr)
 \le\Delta(E_{\triangle}^R\cup E_{\triangle}^H)+\Delta_*(\mathcal A)
 \le t_{\rm prep}n.
\end{equation*}
\end{proof}

\paragraph{Completing the reserved cycles.}

We apply Proposition~\ref{prop:completion:ordinary-construction} to $\mathcal R$ using Claim~\ref{clm:ordinary:residual}.
Since $d_H(w)=r_*k_*$, the decomposition supplies exactly $k_*$
vertex-disjoint rim cycles at each hub $w$. These cycles exhaust
$N_H(w)$, which consists of the vertices not in $\widehat\Phi_w(V(F_w^\circ))$,
so assigning them to the reserved components gives a spanning copy
of $F_w$. The edge sets of the embedded copies of $F_w^\circ$, together with
$E(R)$, partition $E(S)$, and the wheel decomposition partitions $E(R)$. Thus the resulting $M$ copies form
the required decomposition of $S$.

Claims~\ref{clm:ordinary:packing}--\ref{clm:ordinary:residual} apply to every
permitted $S$ with $A=E_{\rm phys}(R_{\mathcal A})$ fixed on this outcome. Let $\mathcal G$ be the
event that $S^0$ contains a set $A\subseteq E(S^0)$ of size at most
$B_{\rm abs}$ such that every corrected graph $S$ permitted for this
$A$ has the asserted decomposition.
Every outcome in $\mathcal E_{\rm ord}$ gives an underlying graph $S^0$
in $\mathcal G$. Since $S^0$ includes each edge of $P$ independently
with probability $\varrho$, we obtain
$\Pr_{S^0}(\mathcal G)\ge\Pr(\mathcal E_{\rm ord})\ge1-\chi-n^{-10}$.

This proves the proposition.
\end{proof}

\section{Long-cycle preparation}
\label{sec:family:long-preparation}
\subsection{Proof of Proposition~\ref{prop:family:long-preparation}}

The proof of Theorem~\ref{thm:family:fixed-set} applies
Proposition~\ref{prop:family:long-preparation} to the long class, and the
proof of Lemma~\ref{lem:family:single-copy} applies it with $\varrho=1$.
Before sampling, Proposition~\ref{prop:completion:marked-construction}
supplies $I$, $J$ and $\pi$. We then sample once. The event
$\mathcal E_{\rm long}$ of Claim~\ref{clm:long:event} supplies the
typed extended subgraph $\mathcal A$ of that proposition and the estimates on the sample
used for every permitted corrected graph $S$.
For each such $S$, we balance the orientation of $S$ and find a packing of
wheels (Claim~\ref{clm:long:packing}). We then choose paths of
length $cd$ in the cycles of each $F_w$ longer than $L_{\rm cut}$, one for
each completion interval and each approximate-packing interval at $w$,
and reserve those of the completion intervals for completion. At each hub~$w$,
each packed marked wheel embeds a selected segment of the path chosen for an
approximate-packing interval, and each packed unmarked wheel embeds a distinct
cycle component of $F_w$ of the same length
(Lemma~\ref{lem:images:residual-prescriptions}). We embed the rest of $F_w$ outside
the interiors of the reserved paths greedily, respecting the prescribed
images (Claim~\ref{clm:long:embedding}).
After the types of some unused arcs are changed
(Lemma~\ref{lem:new:marked-indegree-correction}), the auxiliary arcs representing the unused arcs, together with certain spokes, form a physically injective, marked $c$-wheel-divisible completion host $\mathcal R$ that satisfies \eqref{item:completion:perturbation:marked} (Claim~\ref{clm:long:residual}). The spokes of $\mathcal R$ join each hub $w$ to the vertices that neither the packing nor the greedy embedding uses at $w$ and to the first vertices of the completion intervals at $w$.
Proposition~\ref{prop:completion:marked-construction} decomposes
$\mathcal R$ into marked $c$-wheels, and
Lemma~\ref{lem:reconstruction:paths} turns the wheels at each hub $w$ into
paths between the prescribed images of the endpoints of the reserved
paths, which complete the embedding of $F_w$.

The proof follows the proof of Keevash and
Staden~\cite[Section~9.2]{KeevashStaden2022} in their Case~$K$, where paths
in the long part of each factor are chosen after the approximate
decomposition and embedded by an exact decomposition
lemma~\cite[Lemma~8.3]{KeevashStaden2022}. The beginning of
Part~\ref{part:main-proof} describes what differs. Keevash and Staden also
orient their graph once, at random with a few
modifications~\cite[Section~1]{KeevashStaden2022}, whereas here the orientation of
each permitted $S$ is balanced after sampling and keeps the sampled directions on
$S[I]$ and on $A$.

\begin{proof}[Proof of Proposition~\ref{prop:family:long-preparation}]
\startlocalclaims
Let $\vartheta,\alpha_0,\epsilon_{\max},\varrho_*$ be given. We may assume
$\alpha_0<1/2$, since otherwise $\vartheta\ge1/2$ gives
$(\vartheta+\alpha_0)n\ge n>D$ for every $D$-regular simple graph on $n$
vertices.
Set $s:=1/100$ and $C_0:=48$, and let
$\beta_{\rm raw}:=\min\{\alpha_0,1/4\}\varrho_*^2s^3/64$, which is the
constant $\beta_{\rm list}$ of Lemma~\ref{lem:list:raw} with
$\min\{\alpha_0,1/4\}$, $\varrho_*s/2$ and $s$ playing the roles of
$\alpha_{\rm list}$, $p_{\rm list}$ and $s_{\rm list}$. Set
$\beta_E:=\beta_{\rm raw}/2$ and $a_E:=e^{-3}s^2\varrho_*/16$.
Fix an integer
$c\ge\max\{c_0(\alpha_0,\varrho_*,s),c_{\rm succ}(\alpha_0/4)\}$, with $c_0$
from Proposition~\ref{prop:completion:marked-construction} and
$c_{\rm succ}$ from Theorem~\ref{thm:four:successor-kernel}, let
$B_{\rm succ}$ be the constant of that theorem for this $c$, with
$\alpha_0/4$ playing the role of $\beta$, and set $t:=s/(c-1)$.
Choose integers $L_{\rm cut},d$ and constants with
\begin{equation*}
 0<\xi\ll\tau\ll\eta_{\rm app}\ll\eta_{\rm match}\ll\lambda
 \ll\frac{1}{L_{\rm cut}}\ll\frac{1}{d}\ll\nu\ll t_{\rm prep}\ll\epsilon
 \ll\epsilon_{\max},\alpha_0,\varrho_*,\frac{1}{c}.
\end{equation*}
Let $\mathcal L_*:=\{3,4,\ldots,\max\{L_{\rm cut},c\}\}$. For
$q\in\mathcal L_*$, let $B_\lambda(q)$ be the constant $B_\lambda$ of
Theorem~\ref{thm:four:dense-spread} with $q$ and $\alpha_0$ playing the
roles of $\ell$ and $\alpha$, and set
$A_q:=c\,32^q\varrho_*^{-q}\max\{B_\lambda(q),B_{\rm succ}\}$.
Let $K_{\rm cd}$ be the constant of Lemma~\ref{lem:pr:wheel-codegrees},
and $C_L,C_T$ those of Lemma~\ref{lem:pr:wheel-codegrees-deletion}, for
$\mathcal L_*$ and these $A_q$, and set
$C_{\rm prep}:=\max\{1,K_{\rm cd},C_L,C_T\}$. We take $\eta_{\rm match}$
at most the constant $\eta$ of Lemma~\ref{lem:preparation:rounding} with
$2\max\{L_{\rm cut},c\}$, $L_{\rm cut}$ and $C_{\rm prep}$ playing the
roles of $R$, $L$ and $C_{\rm cg}$. For the orientation estimates, set
$\alpha_{\rm or}:=\min\{\alpha_0,1/4\}$ and $\beta_{\rm un}:=\alpha_{\rm or}\varrho_*^2\nu^2/8$.
These constants, including the integer $L_{\rm cut}\ge3$ and $\xi$, do not
depend on $\chi$ or on the input graphs. Given $\chi$, let $M_{\rm abs}$
be the integer of Proposition~\ref{prop:completion:marked-construction}
with $s$, $2t_{\rm prep}$ and $1$ playing the roles of $s_*$,
$\zeta_{\rm rem}$ and $L_0$, set $B_{\rm abs}:=4M_{\rm abs}^2$, and let
$1/n\ll\chi,\xi$.

Since $\vartheta\ge1/2$, the hypothesis $D\ge(\vartheta+\alpha_0)n$ gives
$D\ge(1/2+\alpha_0)n$, the degree hypothesis of
Proposition~\ref{prop:completion:marked-construction}. As $P$ is
$D$-regular, it also gives $\delta(P)\ge(1/2+\alpha_0/4)n$, so $P$ satisfies
the degree hypotheses of
Theorem~\ref{thm:four:successor-kernel} with $\alpha_0/4$ playing
the role of $\beta$.

\subsubsection*{Sampling}
\label{step:long:sample}
Set $m:=|U|$, so that $\varrho=2m/D$ and $\varrho_*n/4\le m\le n$. We fix a
cyclic orientation of every cycle of each $F_w$ and regard $F_w$ as a
vertex-disjoint union of directed cycles.
A corrected graph $S$ is required to satisfy
\begin{equation}
 d_S(v)=2m\quad(v\in V),\qquad \Delta(S\triangle S^0)\le\xi n,
 \qquad S[I]=S^0[I],\qquad A\subseteq E(S),
 \label{eq:family:long-slice}
\end{equation}
for the sets $I$ and $A$ chosen below before $S$.

\paragraph{Component fractions and sampling probabilities.}
For $w\in U$ and $r\ge3$, let
$f_{r,w}:=r\,\#\{\text{components of }F_w\text{ of length }r\}/n$ be the
fraction of vertices of $F_w$ in $r$-cycles, and set
$\ell_w:=\sum_{r>L_{\rm cut}}f_{r,w}\ge1/2$.
Let $\mathcal R_w:=\{r\le L_{\rm cut}:f_{r,w}\ge\nu/(100L_{\rm cut})\}$
be the set of short cycle lengths used in the approximate packing at $w$.
The remaining short-cycle fraction
$f_{{\rm rare},w}:=\sum_{r\le L_{\rm cut},\ r\notin\mathcal R_w}f_{r,w}$
is at most $\nu/100$.
Define
\begin{equation*}
\begin{split}
 a_w&:=(1-\nu)\ell_w/c-t,\qquad
 f_{{\rm pack},w}:=(1-\nu)\sum_{r\in\mathcal R_w}f_{r,w},\qquad
 b_w:=(c-1)a_w+f_{{\rm pack},w},\\
 u_w&:=1-s-t-a_w-b_w=\nu+(1-\nu)f_{{\rm rare},w}.
\end{split}
\end{equation*}
Then $a_w\ge1/(3c)$, $b_w\ge1/4$,
$\nu\le u_w\le2\nu$, and $t+a_w\le1/c\le1/8$.
In the sampling below, $s$, $t$, $a_w$ and $b_w$ are the probabilities that
a pair $vw$ is a type-$0$ completion spoke, a type-$K$ completion spoke, a
type-$K$ spoke for approximate packing and a type-$0$ spoke for approximate
packing, respectively.
By \eqref{eq:profiles:long-interval-count} below, the completion and
approximate-packing intervals at $w$ number about $(t+a_w)n/d$, so the
paths of length $cd$ chosen for them later use about
$c(t+a_w)n=(1-\nu)\ell_wn$ edges of the cycles of $F_w$ longer than
$L_{\rm cut}$.
A pair $vw$ will be unassigned with probability $u_w$. In the proof of
Claim~\ref{clm:long:embedding}, the lower bound $u_w\ge\nu$ leaves at
least $\nu n/4$ vertices in the subgraph of each factor still to be
embedded after the approximate packing, which gives room for the
prescribed images used later.
Since $t+a_w\le1/8$, $s+b_w=1-u_w-(t+a_w)$ and $u_w\ge\nu\ge(t+a_w)/d$
(as $t+a_w\le1/c$ and $1/d\ll\nu$), the functions $(a_w),(b_w)$ satisfy
\eqref{eq:completion:pair-feasibility}. We apply
Proposition~\ref{prop:completion:marked-construction} with $s$,
$2t_{\rm prep}$, $1$, $a_w$ and $b_w$ playing the roles of $s_*$,
$\zeta_{\rm rem}$, $L_0$, $a_u$ and $b_u$, to choose $I,J$ and $\pi$
before sampling the states of the edges of $P$ and of the pairs
$vw\in V\times U$. As $\epsilon\le\epsilon_{\max}$, we have
$|I|\le\epsilon_{\max}n$.

\paragraph{Sampling the spokes at each hub.}
We sample the assignments $(\sigma_{\mathcal X}(vw))_{v\in V,w\in U}$
according to Definition~\ref{def:completion:marked-sample} with parameters
$c,s,d,(a_w),(b_w)$ and interval families
$\mathcal X_w^1,\mathcal X_w^2$.
For each fixed hub $w$, the extended intervals in
$\mathcal X_w^1\cup\mathcal X_w^2$ are pairwise disjoint. The set
$\overline X_w$ of vertices outside these extended
intervals satisfies $\sigma_{\mathcal X}(xw)=B_{w,x}$ for
$x\in\overline X_w$ by \eqref{eq:interval:assignment}.
For every $v\in V$ and $w\in U$, $\sigma_{\mathcal X}(vw)$ takes the values
$1,2,\mathrm o_1,\mathrm o_2$ with probabilities $t,a_w,s,b_w$,
respectively (Lemma~\ref{lem:interval:raw-law}).

\paragraph{Sampling the edges of $P$.}
Set $\bar u:=m^{-1}\sum_wu_w$ and
\begin{equation}
 p_1:=\varrho s/2,\quad p_{K,1}:=\varrho t/2,\qquad
 p_2:=D^{-1}\sum_w b_w,\quad p_{K,2}:=D^{-1}\sum_w a_w.
 \label{eq:family:long-rim-probs}
\end{equation}
By the definitions of $p_2$, $p_{K,2}$, $\bar u$ and $u_w$, we have
$2(p_2+p_{K,2})=\varrho(1-s-t-\bar u)$. Since $m/D=\varrho/2$, the bounds
$b_w\ge1/4$ and $a_w\ge1/(3c)$ give $p_2\ge\varrho_*/8$ and
$p_{K,2}\ge\varrho_*/(6c)$.
Independently for each $e\in E(P)$, and independently of the arrays
$(A_{w,a}),(G_{w,a}),(B_{w,x})$ determining the spoke assignments, we
choose its state: completion with type $0$ or $K$, with probabilities
$2p_1$ and $2p_{K,1}$, approximate packing with type $0$ or $K$, with
probabilities $2p_2$ and $2p_{K,2}$, unassigned in this class with probability
$\varrho\bar u$, or outside this class with probability $1-\varrho$.
These probabilities sum to one, since
$2(p_1+p_{K,1}+p_2+p_{K,2})+\varrho\bar u=\varrho$.
Independently for each edge, of these states and of the arrays
$(A_{w,a}),(G_{w,a}),(B_{w,x})$, we choose either orientation with probability $1/2$. Thus \eqref{eq:family:long-rim-probs} gives the probability of each of
these four typed states with a specified direction.
Let $S^0$ be the spanning subgraph of $P$ formed by the edges in the
completion, approximate-packing or unassigned state. Its edges are
retained from $P$ independently with probability $\varrho$. Let
$D_{\rm raw}$ be the orientation of $S^0$ given by the chosen orientations.

\paragraph{Unassigned edges and spokes.}
Let $G_{\rm un}$ be the graph of physical edges in the unassigned state,
and set
\begin{equation*}
 T_w^{\rm un}:=V\setminus\left(
 \bigcup_{g=1}^2\bigcup_{I_a\in\mathcal X_w^g}I_a
 \ \cup\ \{v\in \overline X_w:B_{w,v}\in\{\mathrm o_1,\mathrm o_2\}\}\right)
\end{equation*}
and $H_{\rm un}^{\rm raw}:=(V,U;\{vw:v\in T_w^{\rm un}\})$.
At $w$, the terminal successor of an interval of either color lies outside every interval
in $\mathcal X_w^1\cup\mathcal X_w^2$ and outside $\overline X_w$, so it belongs to
$T_w^{\rm un}$. By the spoke probabilities above,
$\Pr(v\in T_w^{\rm un})=1-t-a_w-s-b_w=u_w$ for all $v\in V$ and $w\in U$.
Claim~\ref{clm:long:event} gives a sampling event $\mathcal E_{\rm long}$
on which the following degree estimates for $G_{\rm un}$ and
$H_{\rm un}^{\rm raw}$ hold simultaneously.
\begin{equation}
\begin{gathered}
 d_{G_{\rm un}}(v;I)=\varrho\bar u\,d_P(v;I)\pm n^{3/4},\qquad
 d_{G_{\rm un}}(v)=\varrho\bar u D\pm n^{3/4}\quad(v\in V),\\
 |T_w^{\rm un}\cap I|=u_w|I|\pm n^{3/4},\qquad
 |T_w^{\rm un}|=u_wn\pm n^{3/4}\quad(w\in U),\\
 |\{w\in U':v\in T_w^{\rm un}\}|=\sum_{w\in U'}u_w\pm n^{3/4}
 \quad(v\in V,\ U'\in\{J,U\}).
\end{gathered}
\label{eq:preparation:long-unassigned-counts}
\end{equation}
\paragraph{Weights for approximate packing in the long class.}
Let $\mathcal L_{\rm app}:=\bigcup_{w\in U}\mathcal R_w$ be the set of lengths allowed for
unmarked candidates at one or more hubs.
We record the type and length of a candidate by a pair in $\mathfrak J:=(\{0\}\times\mathcal
L_{\rm app})\mathbin{\dot\cup}\{(K,c)\}$, with tuple lengths
$q_{(0,r)}:=r$ and $q_{(K,c)}:=c$. For $j\in\mathfrak J$, let $\mathcal T_j\subseteq V^{q_j}$
consist of the pairwise $(3d,\pi)$-separated
ordered tuples whose physical rim edges lie in $E(P)$. These edges are
$\{x_i,x_{i+1}\}$ for $0\le i<q_j$, with $x_{q_j}:=x_0$, except that the final edge is
$\{x_{c-1},\pi(x_0)\}$ when $j=(K,c)$.
Thus a type-$0$ auxiliary arc $x\to y$ of a tuple requires
$\{x,y\}\in E(P)$ and $\operatorname{dist}_\pi(x,y)>3d$, whereas the
type-$K$ arc $x_{c-1}\to x_0$ of a marked tuple requires
$\{x_{c-1},\pi(x_0)\}\in E(P)$ and $\operatorname{dist}_\pi(x_{c-1},x_0)>3d$.
Each tuple has distinct physical edges
(Section~\ref{subsec:preparation:shared-candidates}).
The candidate index set is
\begin{equation*}
\mathcal I^{\rm long}_{\rm app} :=\{(0,w,r,\mathbf x):w\in U,\ r\in\mathcal R_w,\ \mathbf x\in\mathcal
T_{(0,r)}\} \mathbin{\dot\cup}\{(K,w,c,\mathbf x):w\in U,\ a_w>0,\ \mathbf x\in\mathcal T_{(K,c)}\}.
\end{equation*}
Let $\mathcal I_{\rm app}:=\mathcal I^{\rm long}_{\rm app}$. We use
$E_V(i),E_U(i)$ and $\iota(i)$ from \eqref{eq:mixed:physical-incidence},
with $E=E(P)\mathbin{\dot\cup}(V\times U)$.
The set $\mathcal I_{\rm app}$ and the weightings, required states and
coefficients defined below do not depend on the sample. They are fixed
before sampling, as \eqref{eq:preparation:raw-concentration} requires.

For each $j\in\mathfrak J$, we fix a weighting
$\lambda_j:\mathcal T_j\to\mathbb R_{>0}$ as follows, and write
$\lambda_r:=\lambda_{(0,r)}$ and $\lambda_{\rm mark}:=\lambda_{(K,c)}$.
For $r\in\mathcal L_{\rm app}$, we have $r\in\mathcal R_w$ for some $w$, so
$f_{r,w}>0$ and $F_w$ has a component of length $r$. Hence
$\delta_{C_r}\le\vartheta$, and $D\ge(\vartheta+\alpha_0)n$ gives
$\delta(P)=D\ge(\delta_{C_r}+\alpha_0)n$. Thus
Theorem~\ref{thm:four:dense-spread}, applied with $P$, $r$ and $\alpha_0$
playing the roles of $G$, $\ell$ and $\alpha$, gives a fractional
$C_r$-decomposition of $P$ whose $r$-cycles have weights between
$B_\lambda(r)^{-1}n^{2-r}$ and $B_\lambda(r)n^{2-r}$. Each unmarked tuple
records a starting vertex and a direction of traversal of its underlying
$r$-cycle, and $\lambda_r$ gives it the weight of that cycle.
Let $\lambda_{\rm mark}$ be the weighting $\lambda_K$ of
Theorem~\ref{thm:four:successor-kernel}, applied with $P$, $\alpha_0/4$,
$3d$ and $\tau/2$ playing the roles of $G$, $\beta$, $b$ and $\tau$. Its
family $\mathcal T_K$ is $\mathcal T_{(K,c)}$.
For each $r\in\mathcal L_{\rm app}$, define
$\eta_r:U\to\mathbb R_{\ge0}$ by
$\eta_r(w):=(1-\nu)f_{r,w}/b_w$ when $r\in\mathcal R_w$,
and $\eta_r(w):=0$ otherwise.

At each type-$0$ rim position $h$ of a candidate $i$, the edge $e_{i,h}$
must be in the approximate-packing type-$0$ state with orientation
$\vec e_{i,h}$, an event of probability $p_2$. At the closing position of a
marked candidate, it must be in the approximate-packing type-$K$ state with
orientation $\vec e_{i,h}$, an event of probability $p_{K,2}$.
An unmarked candidate requires $\sigma_{\mathcal X}(x_hw)=\mathrm o_2$ for
$0\le h<r$, and a marked candidate requires
$\sigma_{\mathcal X}(x_0w)=2$ and $\sigma_{\mathcal X}(x_hw)=\mathrm o_2$
for $1\le h<c$.
On $\mathcal I^{\rm long}_{\rm app}$ let
\begin{equation}
 \Omega^{\rm long}(K,w,c,\mathbf x)
 :=\frac{\lambda_{\rm mark}(\mathbf x)}{Dp_2^{c-1}p_{K,2}b_w^{c-1}},\qquad
 \Omega^{\rm long}(0,w,r,\mathbf x)
 :=\frac{\eta_r(w)\lambda_r(\mathbf x)}{rDp_2^r b_w^{r-1}}.
\label{eq:preparation:long-coefficients}
\end{equation}
Let
$\Omega:=\Omega^{\rm long}$. Let $\sigma_{\rm app}(e)$ record the sampled state
of $e\in E(P)$, including its direction and type when assigned to approximate packing,
and set $\sigma_{\rm app}(vw):=\sigma_{\mathcal X}(vw)$ for $vw\in V\times U$.
For $e\in E(P)$, let $\Sigma_e^{\rm app}$ consist of the approximate-packing states that satisfy the
following distance condition. For either orientation $x\to y$ of $e$, the type-$0$ state requires
$\operatorname{dist}_\pi(x,y)>3d$. The type-$K$ state requires
$\operatorname{dist}_\pi(x,\pi^{-1}(y))>3d$, and each type-$K$ state in $\Sigma_e^{\rm app}$ represents the
typed arc $(x\to\pi^{-1}(y),K)$, with physical image $e$.
For $e=vw\in V\times U$, let $\Sigma_e^{\rm app}:=\{\mathrm o_2,2\}$,
the two values of $\sigma_{\mathcal X}(vw)$ used by approximate packing.
The root-state pairs of positive probability form the set
\begin{equation}
 \mathcal R_{\rm app}^+
 :=\{(e,a):e\in E,\ a\in\Sigma_e^{\rm app},\ \Pr(\sigma_{\rm app}(e)=a)>0\}.
\label{eq:preparation:long-root-domain}
\end{equation}
For $j\in\{0,K\}$, let $D_{\rm app}^j$ be the digraph on $V$ containing
$x\to y$ exactly when $e=\{x,y\}\in E(P)$ and the sampled state
$\sigma_{\rm app}(e)\in\Sigma_e^{\rm app}$ orients $e$ from $x$ to $y$ and assigns it type $j$.
Let $H_{\rm app}^0,H_{\rm app}^K$ be the bipartite graphs on $(V,U)$ with
\begin{equation*}
 E(H_{\rm app}^0):=\{xw:w\in U,\ x\in \overline X_w,\ B_{w,x}=\mathrm o_2\},\qquad
 E(H_{\rm app}^K):=\{xw:w\in U,\ x\in\bigcup\mathcal X_w^2\}.
\end{equation*}
Let $\mathcal H:=\mathcal H(\sigma_{\rm app})$ in
\eqref{eq:preparation:incidence-hypergraph}, with $\mathcal I_{\rm app}$
playing the role of $\mathcal I$, and
with $s_i(f)$ the state required above by candidate $i$ at
$f\in\iota(i)$. Then
\begin{equation*}
V(\mathcal H)=
 \{\{x,y\}:(x,y)\in E(D_{\rm app}^0)\cup E(D_{\rm app}^K)\}
 \mathbin{\dot\cup}E(H_{\rm app}^0)\mathbin{\dot\cup}E(H_{\rm app}^K),
\end{equation*}
and its hyperedges are the realized candidate wheels, retaining their
indices. For $F\subseteq P$, use $\mathcal H_F,\Omega_F$ and the sums
$Z^F_{e,a},T^F_{r,w}$ in
\eqref{eq:preparation:wheel-deletion}--\eqref{eq:preparation:wheel-potential}.

\paragraph{Completion intervals and marked indegree targets.}
For each $w\in U$, let
\begin{equation*}
 \mathcal I_w:=\mathcal X_w^1,\qquad Y_w:=\bigcup\mathcal I_w,
 \qquad O_{1,w}:=\{x\in \overline X_w:B_{w,x}=\mathrm o_1\}.
\end{equation*}
Let $H_1^0$ be the bipartite graph on $(V,U)$ with
$E(H_1^0):=\{xw:x\in O_{1,w},\ w\in U\}$.
Let $q_1(w):=t$ and $q_2(w):=a_w$, and define
\begin{equation*}
 h_K(v):=|\{w:v\in Y_w\}|,\qquad f_K(v):=h_K(\pi^{-1}(v)).
\end{equation*}
For each $v\in V$, $h_K(v)$ counts the hubs whose completion intervals contain $v$.
After the embeddings of Claim~\ref{clm:long:embedding}, exactly $f_K(v)$
of the remaining arcs entering $v$ must have type $K$. Indeed, giving type
$K$ to an arc $x\to v$ contributes one to the
marked auxiliary indegree at $\pi^{-1}(v)$, which must equal the number
$h_K(\pi^{-1}(v))$ of marked spokes there.
Both functions are fixed by the interval sample.

\paragraph{The common sampling event.}
Let $D_{\rm sel,raw}^0$ and $D_{\rm sel,raw}^K$ consist of the arcs of
$D_{\rm raw}$ whose edges are in the completion state with type $0$ and
type $K$, respectively, and let $D_1^0$ be the subdigraph of
$D_{\rm sel,raw}^0$ of the arcs $x\to y$ with
$\operatorname{dist}_\pi(x,y)>3d$.
The completion states are independent over the edges and independent of
the spoke assignments, and the directed completion states of types $0$ and
$K$ have probabilities $p_1$ and $p_{K,1}$, which are the probabilities $p$ and
$p_K$ of \eqref{eq:family:marked-probabilities}. Let
$\mathcal B:=(R^0_{\mathcal B},R^K_{\mathcal B},H^0_{\mathcal B},H^K_{\mathcal B})$,
where $R^0_{\mathcal B}:=D_1^0$, $H^0_{\mathcal B}:=H_1^0$,
\begin{equation*}
 E(R^K_{\mathcal B}):=\{x\to\pi^{-1}(y):x\to y\in E(D_{\rm sel,raw}^K),\
 \operatorname{dist}_\pi(x,\pi^{-1}(y))>3d\}
\end{equation*}
and $E(H^K_{\mathcal B}):=\{vw:v\in Y_w,\ w\in U\}$. Then $\mathcal B$ is the
marked random completion subgraph with parameters $c,\varrho,s,d,(a_w),(b_w)$
(Definition~\ref{def:completion:marked-sample}).
Let $\mathcal E_{\rm comp}$ be the event that
Proposition~\ref{prop:completion:marked-construction} supplies
one $\mathcal A$ for which its conclusion holds for every physically
injective, marked $c$-wheel-divisible completion host $\mathcal R$
satisfying \eqref{item:completion:perturbation:marked}, with this
random completion subgraph $\mathcal B$.
Its failure probability is at most $\chi+n^{-12}$.

\Needspace{8\baselineskip}
\begin{localclaim}\label{clm:long:event}
There is an event $\mathcal E_{\rm long}\subseteq\mathcal E_{\rm comp}$
on which all the following conclusions hold simultaneously.
\begin{enumerate}[label=\textup{(\roman*)}]
\item The sampled orientation $D_{\rm raw}$ satisfies
\begin{equation*}
\begin{gathered}
 d_{D_{\rm raw}}^+(v)=\varrho D/2\pm n^{3/5}\quad(v\in V),\\
 |\{z\in V\setminus I:x\to z\to y\text{ in }D_{\rm raw},\ xz,zy\in E(G_{\rm un})\}|
 \ge\beta_{\rm un}n\quad(x\ne y).
\end{gathered}
\end{equation*}
The indegrees of $D_{\rm sel,raw}^K$ and $D_{\rm sel,raw}^0$ satisfy
\begin{equation}
 d^-_{D_{\rm sel,raw}^K}(v)=mt\pm n^{3/4},\qquad
 d^-_{D_{\rm sel,raw}^0}(v)=ms\pm n^{3/4}
 \quad(v\in V).
 \label{eq:preparation:long-selected-indegrees}
\end{equation}
\item With $E_w^{\rm end}:=\{a,\pi^d(a):I_a\in\mathcal X_w^1\cup\mathcal X_w^2\}$ for each
$w\in U$, we have
\begin{align}
 |\mathcal X_w^g| &= q_g(w)n/d\pm n^{3/4}/d
       &&(w\in U,\ g\in\{1,2\}), \label{eq:profiles:long-interval-count}\\
 |\{w\in U:v\in E_w^{\rm end}\}| &\le2n/d
       &&(v\in V), \label{eq:profiles:long-start-count}\\
 h_K(v) &= mt\pm n^{3/5}
       &&(v\in V). \label{eq:family:final-marked-count}
\end{align}
The degree estimates for $G_{\rm un}$ and $H_{\rm un}^{\rm raw}$
in \eqref{eq:preparation:long-unassigned-counts} also hold.
\item The potential loads $Z_{e,a}$, the total weights $T_{r,w}$
of realized unmarked $r$-wheel candidates at $w$, and the weighted
codegrees in $\mathcal H$ satisfy
\begin{equation*}
 Z_{e,a}=1\pm \eta_{\rm app}\quad((e,a)\in\mathcal R_{\rm app}^+),\qquad
 d_\Omega^{\mathcal H}(e,f)\le K_{\rm cd}/n\quad(e\ne f\in V(\mathcal H)),
\end{equation*}
\begin{equation*}
 T_{r,w}=(1-\nu)f_{r,w}n/r\pm \eta_{\rm app}n
 \quad(w\in U,\ r\in\mathcal R_w).
\end{equation*}
\item Each list $O_{1,w}$ is $\beta_{\rm raw}$-extending in $D_1^0$
(Definition~\ref{def:lists:extending}). For all distinct $x,y\in V$,
\begin{equation}
 |N_{H_1^0}(x)\cap N_{H_1^0}(y)|\ge2a_En.
 \label{eq:family:long-common-index}
\end{equation}
\end{enumerate}
Moreover,
\begin{equation*}
 \Pr(\mathcal E_{\rm long})\ge1-\chi-n^{-10}.
\end{equation*}
\end{localclaim}
\begin{proof}
The estimates for $D_{\rm raw}$ and the counts follow from Chernoff's inequality
(Lemma~\ref{lem:prelim:chernoff}) and McDiarmid's inequality
(Theorem~\ref{thm:prelim:bounded-differences}), the loads from the weight sums at a
prescribed edge or vertex and \eqref{eq:preparation:raw-concentration},
and the lists from Lemma~\ref{lem:list:raw}.

\paragraph{Outdegrees, two-edge paths and selected indegrees in $D_{\rm raw}$.}
Each outdegree in $D_{\rm raw}$ is a sum of $D$ independent
indicators of mean $\varrho/2$, so it has mean $\varrho D/2$.
McDiarmid's inequality (Theorem~\ref{thm:prelim:bounded-differences}) and a union bound over all
vertices bound the probability of an outdegree deviation
greater than $n^{3/5}$ by $2n\exp(-2n^{1/5})$.
Fix distinct $x,y$. As $|I|\le\epsilon n$ and $\epsilon\le\alpha_{\rm or}$, at least
$2D-n-\epsilon n\ge\alpha_{\rm or}n$ vertices lie in $N_P(x)\cap N_P(y)\setminus I$.
For each such $z$, the event that $xz,zy$ are unassigned and $x\to z\to y$ is a path
of $D_{\rm raw}$ has probability $(\varrho\bar u/2)^2\ge(\varrho_*\nu/2)^2$, as
$\varrho\ge\varrho_*$ and $\bar u\ge\nu$.
For fixed $x\ne y$, these events use disjoint pairs of physical edges as
$z$ varies, and hence are independent. The expected number of such $z$
is at least $2\beta_{\rm un}n$.
Chernoff's inequality (Lemma~\ref{lem:prelim:chernoff}) bounds the failure
over all ordered pairs by $n^2\exp(-\beta_{\rm un}n/4)$.
Fix $v\in V$. By \eqref{eq:family:long-rim-probs}, the
probabilities that a given incident edge is directed into $v$ and
in the completion state with type $K$ or type $0$ are $p_{K,1}$ and $p_1$,
respectively. Summing over the $D$ incident edges of $P$ gives
$\mathbb E d^-_{D_{\rm sel,raw}^K}(v)=p_{K,1}D=mt$ and
$\mathbb E d^-_{D_{\rm sel,raw}^0}(v)=p_1D=ms$.
For each type, the indicators for distinct incident edges are independent.
Theorem~\ref{thm:prelim:bounded-differences} and a union bound over both
types and all $v\in V$ give
\eqref{eq:preparation:long-selected-indegrees} with failure probability
at most $4n\exp(-2n^{1/2})$.

\paragraph{Interval counts and marked spoke degrees.}
For each $w\in U$ and $g\in\{1,2\}$, the count $|\mathcal X_w^g|$ depends
only on the $2n$ variables $A_{w,a},G_{w,a}$ for $a\in V$, and changing one
of them changes the count by at most $2d+1$.
As $\Pr(I_a\in\mathcal X_w^g)=q_g(w)/d$ (see the proof of Lemma~\ref{lem:interval:raw-law}),
Theorem~\ref{thm:prelim:bounded-differences} gives
\eqref{eq:profiles:long-interval-count} for all $w$ and $g$ with failure
probability at most $4n\exp(-n^{1/2}/(d^2(2d+1)^2))$.
For fixed $v\in V$, the events $v\in E_w^{\rm end}$ and the events $v\in Y_w$ depend
only on the variables $A_{w,a},G_{w,a}$ of the hub $w$, so each of these two families is
independent over $w$ (Definition~\ref{def:four:local-interval-law}). Each event
$v\in E_w^{\rm end}$ has probability at most $2(t+a_w)/d\le2/(cd)$, as $I_v$ and
$I_{\pi^{-d}(v)}$ each lie in $\mathcal X_w^1\cup\mathcal X_w^2$ with probability
$(t+a_w)/d$. By
Lemma~\ref{lem:interval:raw-law}, $\Pr(v\in Y_w)=t$, as $Y_w$ is the union of the
color-$1$ intervals at $w$. Theorem~\ref{thm:prelim:bounded-differences} with deviation
$n^{3/5}$, applied to these two sums of $m\le n$ indicators, and a union bound over $v$
give \eqref{eq:profiles:long-start-count}, as $2n/(cd)+n^{3/5}\le2n/d$,
and \eqref{eq:family:final-marked-count}, with failure probability at most
$4n\exp(-2n^{1/5})$.
For each $v\in V$, the degrees $d_{G_{\rm un}}(v;I)$ and
$d_{G_{\rm un}}(v)$ are sums of independent edge indicators.
For each $w\in U$, the counts $|T_w^{\rm un}\cap I|$ and
$|T_w^{\rm un}|$ depend on the $3n$ variables $A_{w,a},G_{w,a},B_{w,x}$
for $a,x\in V$, and by Lemma~\ref{lem:interval:raw-law} changing one of
them changes at most $3d+1$ indicators $\ind_{\{v\in T_w^{\rm un}\}}$.
For each $v\in V$, the indicators $\ind_{\{v\in T_w^{\rm un}\}}$ are
independent as $w$ varies. Theorem~\ref{thm:prelim:bounded-differences}
gives each of the estimates in
\eqref{eq:preparation:long-unassigned-counts} with failure probability at
most $2\exp(-n^{1/2}/(2(3d+1)^2))$, so all six families hold with failure
probability at most $n^{-13}$. In particular,
$\Delta(G_{\rm un}),\ \Delta(H_{\rm un}^{\rm raw}) \le2\nu n+n^{3/4}$,
as $u_w\le2\nu$, $|U|\le n$ and $D\le n$.

\paragraph{Weights at a prescribed edge or vertex position.}
For $j\in\mathfrak J$, write $\vec e_{j,\ell}(\mathbf x)$ for the
directed physical edge at position $\ell$ of a tuple $\mathbf x$, as in
\eqref{eq:mixed:ordered-physical-map},
and let $v_{j,\ell}(\mathbf x):=x_\ell$ for $0\le\ell<q_j$.
For an unmarked tuple of length $r$, use $x_r:=x_0$.
The functions $(\lambda_j)_{j\in\mathfrak J}$ have positional error $\tau$ if
\begin{equation*}
 \sum_{\substack{\mathbf x\in\mathcal T_j\\\vec e_{j,\ell}(\mathbf x)=\vec e}} \lambda_j(\mathbf x)=1\pm \tau,\qquad
 \sum_{\substack{\mathbf x\in\mathcal T_j\\v_{j,\ell}(\mathbf x)=v}} \lambda_j(\mathbf x)=D\pm \tau D
\end{equation*}
for every $j\in\mathfrak J$, $0\le\ell<q_j$ and $v\in V$, where the first
estimate is required for every directed physical edge
$\vec e=(x,y)$ with $xy\in E(P)$ and
$\operatorname{dist}_\pi(x,\pi^{-1}(y))>3d$ when
$j=(K,c)$ and $\ell=c-1$, and with
$\operatorname{dist}_\pi(x,y)>3d$ at every other position.

Every ordered tuple of distinct vertices traversing an $r$-cycle of $P$
gets the weight of that cycle, and $\lambda_r$ is the restriction of this
weighting to $\mathcal T_{(0,r)}$. Before restriction, for each fixed $\ell$,
the tuples with $(x_\ell,x_{\ell+1})=(x,y)$ have total weight one for each
$(x,y)$ with $xy\in E(P)$, as the $r$-cycles through $xy$ have total weight
one and each has one such traversal. The tuples with $x_\ell=x$ have total
weight $D$, as each of the $D$ edges at $x$ lies in $r$-cycles of total
weight one, and each $r$-cycle through $x$ uses two of these edges and has
two such traversals.
By the tuple count in Section~\ref{subsec:preparation:shared-candidates},
imposing $(3d,\pi)$-separation on these tuples, whose weights are
$O(n^{2-r})$, loses $O(1/n)$ for each edge $x\to y$
with $\operatorname{dist}_\pi(x,y)>3d$ and $O(1)$ for each vertex.
For sufficiently large $n$ these losses are at most $\tau$ and $\tau D$,
respectively. For $\lambda_{\rm mark}$, the application of
Theorem~\ref{thm:four:successor-kernel} above already gives
positional error at most $\tau/2$ on $\mathcal T_{(K,c)}$, including
at the closing position with fixed entries $x,\pi^{-1}(y)$. Thus both
weightings have positional error at most $\tau$.

\paragraph{Expected loads on physical rim edges and spokes.}
Using the candidate weights in \eqref{eq:preparation:long-coefficients}, we
compute $\mathbb EZ_{e,a}$ for $(e,a)\in\mathcal R_{\rm app}^+$ and $\mathbb ET_{r,w}$
for $w\in U$ and $r\in\mathcal R_w$. For each candidate
$i$, the $(3d,\pi)$-separation of its entries $x_h$ makes the events
$\sigma_{\mathcal X}(x_hw)=s_i(x_hw)$ at its spokes independent
(Lemma~\ref{lem:interval:raw-law}). The events
$\sigma_{\rm app}(f)=s_i(f)$ at its physical rim edges are
independent of each other and of those spoke events, since the rim edges
are distinct and sampled independently of the spoke assignments.
So a marked candidate $i=(K,w,c,\mathbf x)$ is realized with probability
$p_2^{c-1}p_{K,2}a_wb_w^{c-1}$, an unmarked candidate $i=(0,w,r,\mathbf x)$ with probability
$p_2^rb_w^r$, and these give, respectively,
\begin{equation*}
 \Omega(i)\Pr(i\text{ realized})=a_w\lambda_{\rm mark}(\mathbf x)/D,\qquad
 \Omega(i)\Pr(i\text{ realized})=\eta_r(w)b_w\lambda_r(\mathbf x)/(rD).
\end{equation*}
In the sum \eqref{eq:preparation:wheel-deletion} with $F=\varnothing$, each
product omits the indicator of $\sigma_{\rm app}(e)=a$, and this event is
independent of the other events of each $i\in\mathcal I(e,a)$. Hence
$\Pr(\sigma_{\rm app}(e)=a)\,\mathbb EZ_{e,a}=\sum_{i\in\mathcal I(e,a)}\Omega(i)\Pr(i\text{ realized})$.
In this sum, we replace the total $\lambda_j$-weight of the tuples with $x_\ell=v$
by $D$ at each position $\ell$ if $e=vw$ is a spoke, and of those with
$\vec e_{j,\ell}(\mathbf x)=\vec e$ by $1$ at each rim position $\ell$ of the type
prescribed by $a$ if $e\in E(P)$, where $\vec e$ is the orientation of $e$ prescribed
by $a$. This gives $a_w$ for $(vw,2)$ and $(c-1)a_w+b_w\sum_r\eta_r(w)=b_w$ for
$(vw,\mathrm o_2)$, where $\sum_r\eta_r(w)=1-(c-1)a_w/b_w$ by the definitions of $b_w$
and $\eta_r(w)$. For a rim root, it gives $D^{-1}\sum_wa_w=p_{K,2}$ if $a$ has type $K$ and
$D^{-1}\sum_w((c-1)a_w+b_w\sum_r\eta_r(w))=D^{-1}\sum_wb_w=p_2$ if $a$ has type $0$,
as the arcs $(x_{c-1}\to x_0,K)$ of the marked candidates are the only auxiliary arcs
of type $K$.
These are the probabilities of the respective root states.
As the replaced totals have nonnegative coefficients, the positional error bounds
for $\lambda_r$ and $\lambda_{\rm mark}$ show that restoring them changes the sum by
at most $\tau$ times its value before restoration. Dividing by
$\Pr(\sigma_{\rm app}(e)=a)>0$ gives $\mathbb EZ_{e,a}=1\pm\tau$ for all
$(e,a)\in\mathcal R_{\rm app}^+$.
Finally, $\mathbb ET_{r,w}$ is the sum of $\Omega(i)\Pr(i\text{ realized})$ over
$i\in\mathcal I^0_{r,w}$, and the bound for tuples with $x_0=v$, summed over $v\in V$,
gives total tuple weight $(1\pm\tau)Dn$. Hence
$\mathbb ET_{r,w}=(1\pm\tau)\eta_r(w)b_wn/r=(1\pm\tau)(1-\nu)f_{r,w}n/r$.

\paragraph{Concentration and codegrees.}
In \eqref{eq:preparation:long-coefficients}, use $D/n\ge1/2$,
$p_2\ge\varrho_*/8$, $p_{K,2}\ge\varrho_*/(6c)$, $b_w\ge1/4$,
$\eta_r(w)\le1/b_w$ and the upper bounds on the weights in
Theorems~\ref{thm:four:dense-spread} and~\ref{thm:four:successor-kernel}.
Then $\Omega(i)\le A_{q_i}n^{1-q_i}$ for every $i\in\mathcal I_{\rm app}$.

We apply \eqref{eq:preparation:raw-concentration} with $\mathcal L_*$ and
$\mathcal I_{\rm app}$ playing the roles of $\mathcal L$ and $\mathcal I$.
The coefficient bound just proved verifies
\eqref{eq:preparation:shared-coefficient-bound}. Thus $Z_{e,a}$ is within
$\eta_{\rm app}/2$ of its mean for every $(e,a)\in\mathcal R_{\rm app}^+$
in \eqref{eq:preparation:long-root-domain}, and on the same event $T_{r,w}$
is within $\eta_{\rm app}n/2$ of its mean for every $w\in U$ and
$r\in\mathcal R_w$.
Together with the values of $\mathbb EZ_{e,a}$ and $\mathbb ET_{r,w}$ above and
$\tau\le\eta_{\rm app}/4$, this proves the load and total bounds of the claim.
Lemma~\ref{lem:pr:wheel-codegrees} and the coefficient bound give the
codegree bound $d_\Omega^{\mathcal H}(e,f)\le K_{\rm cd}/n$.

\paragraph{Embedding lists and common spoke neighbors.}
We apply Lemma~\ref{lem:list:raw} with the following objects and parameters.
\begin{center}
\begin{tabular}{r|cccccc}
object/parameter & $P$ & $\varnothing$ & $U$ & $w\mapsto t+a_w$ & $w\mapsto s$ & $p_1$\\\hline
playing the role of & $G$ & $X$ & $W$ & $q$ & $s$ & $p$
\end{tabular}

\smallskip
\begin{tabular}{r|cccc}
object/parameter & $\min\{\alpha_0,1/4\}$ & $\varrho_*s/2$ & $s$ & $\varrho_*/4$\\\hline
playing the role of & $\alpha_{\rm list}$ & $p_{\rm list}$ & $s_{\rm list}$ & $\kappa$
\end{tabular}
\end{center}
Here $p_1$ is the probability
that an edge of $P$ is in the completion type-$0$ state with a specified
direction. For this application only, we treat the intervals in
$\mathcal X_w^1\cup\mathcal X_w^2$ as a single color-$2$ family and read
label colors $\mathrm o_1,\mathrm o_2,\bot$ as $0,\bot,\bot$, respectively.
The lemma's $D_0$, $H_0$ and $L_w^0$ are then $D_1^0$, $H_1^0$ and
$O_{1,w}$. Its hypotheses follow from $D\ge(1/2+\alpha_0)n$,
\eqref{eq:completion:pair-feasibility}, $\varrho\ge\varrho_*$,
$\varrho_*n/4\le m\le n$ and $L_\pi>10d$. So, with probability at least $1-n^{-20}$, every $O_{1,w}$ is
$12\beta_{\rm raw}$-extending, and hence $\beta_{\rm raw}$-extending, in
$D_1^0$, and \eqref{eq:list:common-indices} gives
$|N_{H_1^0}(x)\cap N_{H_1^0}(y)|\ge e^{-3}s^2m/2\ge
e^{-3}s^2\varrho_*n/8=2a_En$ for all distinct $x,y\in V$. This proves
\eqref{eq:family:long-common-index}.

Let $\mathcal E_{\rm long}$ be the intersection of $\mathcal E_{\rm comp}$
with the events used above to establish parts (i)--(iv) of this claim.
The failure probabilities for these additional events sum to at most
$n^{-12}$ for large $n$, so
$\Pr(\mathcal E_{\rm long}^c)\le\chi+2n^{-12}\le\chi+n^{-10}$.
\end{proof}

\paragraph{Loads after deleting rim edges.}
On $\mathcal E_{\rm long}$, Claim~\ref{clm:long:event} bounds $Z_{e,a}$ and $T_{r,w}$.
Lemma~\ref{lem:pr:wheel-codegrees-deletion}, applied with
$\mathcal I^{\rm long}_{\rm app}$, $\Omega^{\rm long}$ and $\mathcal L_*$ playing the roles
of $\mathcal I$, $\Omega$ and $\mathcal L$, bounds their changes after deletion
by~\eqref{eq:preparation:common-deletion}, and
restricting the nonnegative weights to $\mathcal H_F$ can only decrease weighted
codegrees. Since $C_L,C_T\le C_{\rm prep}$, for every $u\ge0$ and $F\subseteq P$ with
$\Delta(F)\le un$ we have
\begingroup\displaywidowpenalty=10000
\begin{equation}
\begin{gathered}
 Z^F_{e,a}=1\pm (\eta_{\rm app}+C_{\rm prep}u)\quad((e,a)\in\mathcal R_{\rm app}^+),\\
 T^F_{r,w}=(1-\nu)f_{r,w} n/r\pm (\eta_{\rm app}+C_{\rm prep}u)n\quad(r\in\mathcal R_w,\ w\in U),\\
 d_{\Omega_F}^{\mathcal H_F}(e,f)\le d_\Omega^{\mathcal H}(e,f)\le K_{\rm cd}/n
 \quad(e,f\in V(\mathcal H_F),\ e\ne f).
\end{gathered}
\label{eq:preparation:long-alteration-bounds}
\end{equation}\endgroup

\subsubsection*{The approximate packing}
We now fix $\mathcal A$ and a permitted corrected graph $S$, balance the orientation of
$S$, and find a wheel packing whose rim arcs keep their sampled directions and types
(Claim~\ref{clm:long:packing}). The estimates of Claim~\ref{clm:long:event} do not depend
on $S$, and \eqref{eq:preparation:long-alteration-bounds} bounds
$Z^F_{e,a}$, $T^F_{r,w}$ and the weighted codegrees in $\mathcal H_F$ when
$F$ consists of the approximate-packing edges absent from $S$.
\paragraph{Fixing $\mathcal A$ and a corrected regular graph.}
Fix any outcome in $\mathcal E_{\rm long}$.
Let $\mathcal A\subseteq\mathcal B$ be the typed extended subgraph supplied by
Proposition~\ref{prop:completion:marked-construction} on this outcome,
with rim graphs $R^0_{\mathcal A},R^K_{\mathcal A}$ and spoke graphs $H^0_{\mathcal A},H^K_{\mathcal A}$,
and let $R_{\mathcal A}:=R^0_{\mathcal A}\mathbin{\dot\cup}R^K_{\mathcal A}$.
Let $A:=E_{\rm phys}(R_{\mathcal A})$ be the set of its physical edges with both endpoints in $V$.
Every edge of $A$ was assigned to completion for this class in
the initial sampling, so $A\subseteq E(S^0)$.
A type-$0$ rim arc $x\to y$ of $\mathcal A$ has physical image $\{x,y\}$, and a type-$K$
rim arc has physical image $\{x,\pi(y)\}$. Hence the endpoints of the edges of $A$ are rim
vertices of $\mathcal A$ or their images under $\pi$, and there are at most $2M_{\rm abs}$
such vertices. Since $P$ is simple,
$|A|\le\binom{2M_{\rm abs}}2\le B_{\rm abs}=4M_{\rm abs}^2$.
The type-$0$ spoke graph of $\mathcal A$ has at most $M_{\rm abs}$ nonisolated vertices,
so its maximum degree is also at most $B_{\rm abs}$.
Fix any $S\subseteq P$ satisfying \eqref{eq:family:long-slice}.
For an orientation $\widehat D$ of $S$, let
$R_{\rm app}(\widehat D):=\{((x,y),j):j\in\{0,K\},\
x\to y\in E(D_{\rm app}^j)\cap E(\widehat D)\}$.
An element $((x,y),j)$ records the arc $x\to y$ in $\widehat D$ and
its sampled type $j$. Its auxiliary representation is $(x\to y,0)$ for $j=0$
and $(x\to\pi^{-1}(y),K)$ for $j=K$.
For a packing $\mathcal P$ of candidate wheels, suppose that at every rim position $h$
of each selected candidate $i$, the ordered endpoints $\vec e_{i,h}$ and
the prescribed arc type $t_{i,h}$ satisfy $(\vec e_{i,h},t_{i,h})\in R_{\rm app}(\widehat D)$.
With $E_V(\mathcal P)$ and $E_U(\mathcal P)$ as in Section~\ref{subsec:preparation:shared-candidates},
define the set of unused auxiliary arcs by
\begin{equation*}
\begin{split}
 L_R(\widehat D,\mathcal P)
 :={}&\{(x\to y,0):((x,y),0)\in R_{\rm app}(\widehat D),\
                    \{x,y\}\notin E_V(\mathcal P)\}\\
 &\mathbin{\dot\cup}\{(x\to\pi^{-1}(y),K):((x,y),K)\in R_{\rm app}(\widehat D),\
                    \{x,y\}\notin E_V(\mathcal P)\}.
\end{split}
\end{equation*}
Let $H_{\rm rem}^j(\mathcal P):=(V,U;E(H_{\rm app}^j)\setminus E_U(\mathcal P))$ for $j\in\{0,K\}$.

\begin{localclaim}\label{clm:long:packing}
For the fixed graph $S$, there exist a balanced orientation $\widehat D$ of $S$
and a physical-edge-disjoint packing $\mathcal P$ of wheels represented by
indices in $\mathcal I^{\rm long}_{\rm app}$. For each selected index $i$
and rim position $h$, we have $(\vec e_{i,h},t_{i,h})\in R_{\rm app}(\widehat D)$.
Every spoke of type $j$ in the packing lies in $H_{\rm app}^j$ for $j\in\{0,K\}$.
Let $J_{\rm or}$ consist of the common edges of $S,S^0$ whose
directions in $\widehat D$ differ from their directions in $D_{\rm raw}$. Then
\begin{equation}
 E(J_{\rm or})\subseteq E(G_{\rm un})\setminus E(P[I]).
 \label{item:orientation:balanced}
\end{equation}
Let $a_{r,w}$ count the unmarked $r$-wheels of $\mathcal P$ with hub $w$. Then
\begin{equation}
 ra_{r,w}=(1-\nu)f_{r,w}n\pm \lambda f_{r,w}n
 \quad(w\in U,\ r\in\mathcal R_w).
 \label{eq:family:long-component-counts}
\end{equation}
\begin{equation*}
 \Delta_{\rm phys}(L_R(\widehat D,\mathcal P)),\Delta(H_{\rm rem}^0(\mathcal P))\le\lambda n.
\end{equation*}
\begin{equation}
 \Delta(H_{\rm rem}^K(\mathcal P))\le\lambda n/4.
 \label{eq:family:long-missing-spokes}
\end{equation}

\end{localclaim}
\begin{proof}
\paragraph{Balancing the orientation.}
Let $D_0$ orient the common edges of $S,S^0$ in their directions in $D_{\rm raw}$ and the
other edges of $S$ arbitrarily. On $\mathcal E_{\rm long}$, for each ordered pair
$x\ne y$, at least $\beta_{\rm un}n$ vertices $z\notin I$ satisfy $x\to z\to y$ in
$D_{\rm raw}$ and $xz,zy\in E(G_{\rm un})$. Removing edges of $S^0$ absent from $S$
destroys at most $2\xi n$ of these paths for each pair. The remaining ones have both arcs
in $D_0$ and both edges in $(E(S)\cap E(G_{\rm un}))\setminus E(P[I])$, as $z\notin I$.
We apply Lemma~\ref{lem:simp:orientation-routing} with $S$,
$(E(S)\cap E(G_{\rm un}))\setminus E(P[I])$, $(\xi+n^{-2/5})n$,
$\beta_{\rm un}-2\xi$ and $\lceil\sqrt{\xi+n^{-2/5}}\,n\rceil$ playing the roles
of $G$, $E_{\rm el}$, $a$, $\beta$ and $L$.
Since $S$ is $2m$-regular, all its degrees are even.
The outdegree estimate for $D_{\rm raw}$ and $\Delta(S\triangle S^0)\le\xi n$
give $d_{D_0}^+(v)=m\pm(\xi+n^{-2/5})n$ for every $v\in V$.
By the hierarchy, the right side of
\eqref{eq:simp:orientation-routing} is at most
$5\sqrt{\xi+n^{-2/5}}\,n+2(\xi+n^{-2/5})n+4<(\beta_{\rm un}-2\xi)n$
for sufficiently large $n$. The resulting orientation $\widehat D$ is balanced.
As $D_0$ agrees with $D_{\rm raw}$ on $E(S)\cap E(S^0)$, and the edges on which
$\widehat D$ and $D_0$ differ lie in $(E(S)\cap E(G_{\rm un}))\setminus E(P[I])$, the graph
$J_{\rm or}$ is the graph $J$ of the lemma, which proves \eqref{item:orientation:balanced}.
In particular, $\widehat D$ agrees with $D_{\rm raw}$ on the edges of $S$ assigned to
completion or approximate packing, which lie in $S^0$, and on the edges of
$S[I]=S^0[I]$.

\paragraph{Choosing individual wheels.}
Let $F\subseteq P$ consist of the physical edges initially assigned
to approximate packing that are absent from $S$. This $F$ is a set of edges of $P$
and is not related to the factors $F_w$. These edges lie in $S^0\setminus S$, so
$\Delta(F)\le\xi n$ by~\eqref{eq:family:long-slice}. All other edges initially assigned to
approximate packing lie in $S$, keep their sampled types and, by~\eqref{item:orientation:balanced},
their sampled directions, so their distance conditions are unchanged.
We use $\mathcal H_F$ and $\Omega_F$ for this $F$.
Let $E_{\rm app}^{\rm phys}:=V(\mathcal H_F)\cap E(P)$.
The map $((x,y),j)\mapsto\{x,y\}$ is a bijection from
$R_{\rm app}(\widehat D)$ to $E_{\rm app}^{\rm phys}$. Indeed, an edge $e$ of $P$ lies in
$E_{\rm app}^{\rm phys}$ exactly when its sampled state lies in $\Sigma_e^{\rm app}$ and it lies in $S$,
and then its sampled direction, which it keeps in $\widehat D$, and its type give its only
preimage. Deleting $F$ removes no spoke vertex.
Every candidate has $2q_i$ distinct incidences, so every edge of
$\mathcal H_F$ has between two and $2\max\{L_{\rm cut},c\}$ vertices.
The family of vertex subsets supplied to
Lemma~\ref{lem:preparation:rounding} consists of the incidence sets
\begin{equation*}
\begin{aligned}
 S_v^R&:=\{e\in E_{\rm app}^{\rm phys}:v\in e\} &&(v\in V),\\
 S_z^0&:=\{e\in E(H_{\rm app}^0):z\in e\},&
 S_z^K&:=\{e\in E(H_{\rm app}^K):z\in e\}
 &&(z\in V\mathbin{\dot\cup} U).
\end{aligned}
\end{equation*}
For each $w\in U$ and $r\in\mathcal R_w$, let $g_{r,w}$ be the indicator of the
unmarked $r$-wheel candidates at $w$. Its total weight is $T^F_{r,w}$.
Each $S_v^R$ has size at most $6n$, and each spoke set $S_z^0,S_z^K$ has size at most $n$.
The number of hypergraph vertices, the number of sets of these three forms and the number
of functions $g_{r,w}$ are each at most $n^3$.
Set $t_{r,w}:=f_{r,w}n/r$. We apply Lemma~\ref{lem:preparation:rounding} to $\mathcal H_F$
with the weighting $\Omega_F$, these sets and these functions, with
$2\max\{L_{\rm cut},c\}$, $C_{\rm prep}$, $L_{\rm cut}$ and $t_{r,w}$ playing the roles
of $R$, $C_{\rm cg}$, $L$ and $t_{g_{r,w}}$. The hierarchy gives
\begin{equation*}
 \eta_{\rm app}+C_{\rm prep}\xi\le
 \min\{\eta_{\rm match},\lambda\nu/(1000L_{\rm cut}^2)\}.
\end{equation*}
For every $e\in V(\mathcal H_F)$, the potential load satisfies
$Z^F_{e,\sigma_{\rm app}(e)}=d_{\Omega_F}^{\mathcal H_F}(e)$.
Thus~\eqref{eq:preparation:long-alteration-bounds} with $u=\xi$ supplies the degree
and codegree bounds, and gives $T^F_{r,w}=(1-\nu)t_{r,w}\pm(\lambda/10)t_{r,w}$, where
$t_{r,w}\ge\nu n/(100L_{\rm cut}^2)$.

Let $\mathcal P$ consist of the wheels represented by the hyperedges
in the resulting matching of $\mathcal H_F$. Their physical edge sets
are pairwise disjoint. Each of these hyperedges is a realized candidate $i$ whose rim
edges avoid $E(F)$. Hence every rim edge $e_{i,h}$ of $i$ lies in $S$ and
has the sampled state with direction $\vec e_{i,h}$, which it keeps in $\widehat D$, and
type $t_{i,h}$, so
$(\vec e_{i,h},t_{i,h})\in R_{\rm app}(\widehat D)$, and every spoke of $i$ of type $j$
lies in $H_{\rm app}^j$. The matching bound for $g_{r,w}$ gives
\eqref{eq:family:long-component-counts} and, since $\lambda<\nu/2$,
$a_{r,w}<t_{r,w}$. Moreover,
$\sum_{r\in\mathcal R_w}r|a_{r,w}-(1-\nu)t_{r,w}|
\le\lambda n\sum_{r\in\mathcal R_w}f_{r,w}\le\lambda n$.
For each $z\in V\cup U$ and $j\in\{0,K\}$, the uncovered vertices of $S_z^j$ are
the unused spokes of $H_{\rm app}^j$ at $z$. Their number is at most $\lambda n/(10d)$,
which gives \eqref{eq:family:long-missing-spokes} and
$\Delta(H_{\rm rem}^0(\mathcal P))\le\lambda n$. For $v\in V$, the number of uncovered
vertices in $S_v^R$ is $d_{\rm phys}(v;L_R(\widehat D,\mathcal P))$, which is at most
$\lambda n$. This gives the bound on $\Delta_{\rm phys}(L_R(\widehat D,\mathcal P))$.
\end{proof}
\subsubsection*{Reserved paths and the rest of the unreserved parts}
Fix the orientation $\widehat D$ and packing $\mathcal P$ supplied by
Claim~\ref{clm:long:packing}. For $I_a\in\mathcal X_w^2$, let
$T_{w,I_a}:=\{j:0\le j<d,\ a_j(I_a)w\in E_U(\mathcal P)\}$,
where $a_j(I_a)=\pi^j(a)$ for the first vertex $a$ of $I_a$.

\paragraph{Choosing the paths and defining the unreserved part.}
At hub $w$ we choose, together, one path for every completion interval in
$\mathcal I_w=\mathcal X_w^1$ and every approximate-packing interval in
$\mathcal X_w^2$, so that all their extensions by two edges at each end are
pairwise vertex-disjoint. By \eqref{eq:profiles:long-interval-count}, the number
of these intervals satisfies
\begin{equation*}
 |\mathcal X_w^1|+|\mathcal X_w^2|
 \le\frac{(t+a_w)n}{d}+\frac{2n^{3/4}}d
 =\frac{(1-\nu)\ell_wn}{cd}+\frac{2n^{3/4}}d.
\end{equation*}
The cycles of $F_w$ longer than $L_{\rm cut}$ contain $\ell_w n$ vertices.
By the hierarchy, $5/(cd+5)+cd/L_{\rm cut}\le\nu/2$,
so the block count following Lemma~\ref{lem:reconstruction:reserved-paths},
with $L_{\rm cut}$ playing the role of $L$, gives at least
$(1-\nu/2)\ell_w n/(cd)$ blocks. Since $\ell_w\ge1/2$,
this exceeds the number of intervals by at least
$\nu n/(4cd)-2n^{3/4}/d>0$ for sufficiently large $n$.
We apply Lemma~\ref{lem:reconstruction:reserved-paths} with $F_w$, these cycles
and $|\mathcal I_w|+|\mathcal X_w^2|$ playing the roles of $F$, $C_1,\ldots,C_k$
and $m$, and partition the
resulting paths into $\mathcal P_{1,w}$ and $\mathcal P_{2,w}$ with bijections
$\theta_{1,w}:\mathcal P_{1,w}\to\mathcal I_w$ and
$\theta_{2,w}:\mathcal P_{2,w}\to\mathcal X_w^2$.
By \eqref{eq:family:long-component-counts} and $\lambda<\nu$, for each
$r\in\mathcal R_w$ the number
$a_{r,w}$ of unmarked $r$-wheels of $\mathcal P$ at $w$ is less than the number
$f_{r,w}n/r$ of $r$-cycles of $F_w$. Let $\kappa_w$ assign these wheels to
distinct components of the same lengths. These lengths are at most
$L_{\rm cut}$, so their components avoid the chosen paths, which lie in cycles
longer than $L_{\rm cut}$.

For $I_a\in\mathcal I_w$, denote its assigned path by
$P_{w,I_a}=(x_0^{w,I_a},\ldots,x_{cd}^{w,I_a})$ and let
$\operatorname{int}(P_{w,I_a}):=\{x_1^{w,I_a},\ldots,x_{cd-1}^{w,I_a}\}$.
These are the paths reserved for completion. We obtain the unreserved part
$F_w^\circ$ of $F_w$ by deleting their edges and internal vertices:
\begin{equation*}
 V(F_w^\circ):=V(F_w)\setminus\bigcup_{I_a\in\mathcal I_w}\operatorname{int}(P_{w,I_a}),
 \qquad E(F_w^\circ):=E(F_w)\setminus\bigcup_{I_a\in\mathcal I_w}E(P_{w,I_a}).
\end{equation*}
Both endpoints of each such path remain in $F_w^\circ$.
Let $B_w:=\{\pi^d(a):I_a\in\mathcal I_w\}$ be the terminal successor set.

By Claim~\ref{clm:long:packing}, the wheels of $\mathcal P$ have directed rims
and pairwise disjoint physical edge sets, $\vec e_{i,h}\in E(\widehat D)$ at every rim
position $h$ of each selected index $i$, and every spoke of
type $j$ lies in $H_{\rm app}^j$. Hence the type-$0$ spokes of $\mathcal P$ at $w$
have their rim endpoints in $\overline X_w$, outside the pairwise disjoint sets
$I'\cup\{I'^+\}$ with $I'\in\mathcal I_w\mathbin{\dot\cup}\mathcal X_w^2$, and the
type-$K$ spokes of $\mathcal P$ at $w$ are the spokes $a_j(I_a)w$ with
$I_a\in\mathcal X_w^2$ and $j\in T_{w,I_a}$. As every cycle of $\pi$ is longer
than $10d$, the vertices $a_0(I'),\ldots,a_d(I')$ are distinct for every
$I'\in\mathcal I_w\mathbin{\dot\cup}\mathcal X_w^2$.
We apply Lemmas~\ref{lem:images:residual-structure} and
\ref{lem:images:residual-prescriptions} with $\operatorname{im}(\kappa_w)$,
$\mathcal I_w$ and $\mathcal X_w^2$ playing the roles of $\mathcal D_w$,
$\mathcal I_{1,w}$ and $\mathcal I_{2,w}$, and with the path families and
bijections chosen above. Lemma~\ref{lem:images:residual-prescriptions} gives
an injective map $\Psi_w:X_w\to V$ on the vertices with prescribed images,
the assigned cycle components and the maximal selected subpaths, with
the directed images specified in that lemma. Write $Q_w$, the subgraph still to be embedded, and $A_w^0$ for
the graph $Q$ and the set $A_0$ of \eqref{eq:images:residual-domains}.
Thus $Q_w$ is obtained from $F_w$ by deleting the assigned cycle components
and the edges and internal vertices of the paths reserved for completion and
of the maximal selected subpaths, and $A_w^0$ consists of the endpoints of the
paths reserved for completion and the junctions of the approximate-packing
paths that remain in $Q_w$. Let $\psi_w:=\Psi_w|_{A_w^0}$ and
$Z_w^{\rm occ}:=\Psi_w(X_w)$. The set $Z_w^{\rm occ}$ consists of the rim endpoints of the type-$0$ spokes of
$\mathcal P$ at $w$, the vertices of $I'\cup\{I'^+\}$ for $I'\in\mathcal X_w^2$, and
the starts and terminal successors of the completion intervals. The definition of
$O_{1,w}$ therefore gives $Z_w^{\rm occ}\cap O_{1,w}=\varnothing$.

For $w\in J$, let
$Z_w^*:=I\setminus(O_{1,w}\cup Y_w\cup B_w\cup Z_w^{\rm occ})$.
Let $D_{\rm rem}$ be the digraph obtained from $\widehat D$ by
deleting the physical directed rim edges used by $\mathcal P$.
Let $P_0:=(V,E_{\rm phys}(D_{\rm rem}))$ and
$G_{\rm sel}:=(V,E_{\rm phys}(R^0_{\mathcal B})\cup E_{\rm phys}(R^K_{\mathcal B}))$, the graph of
physical rim edges of the random completion subgraph $\mathcal B$.
Let $A_{\rm sel}^{K}$ be the set of arcs $x\to y$ of $D_{\rm rem}$ such that
$\{x,y\}$ was assigned type $K$ for completion in the initial
sampling and
$\operatorname{dist}_\pi(x,\pi^{-1}(y))>3d$.
By~\eqref{item:orientation:balanced}, $x\to y$ is the sampled direction of $\{x,y\}$. Define the graph
$F_{\rm bad}$ on $V$ by
\begin{equation*}
E(F_{\rm bad}):={}\bigl(E(P_0[I])\setminus E(G_{\rm sel}[I])\bigr) {}\cup\bigl\{\{x,y\}:x\to y\in E(D_{\rm
rem})\setminus A_{\rm sel}^{K},\ \operatorname{dist}_\pi(x,y)\le3d\bigr\}.
\end{equation*}
Let $Z_w^{\rm req}:=Z_w^*$ for $w\in J$ and $Z_w^{\rm req}:=\varnothing$ for
$w\in U\setminus J$.
Since $\mathcal A\subseteq\mathcal B$, the type-$0$ spoke graph $H^0_{\mathcal A}$
of $\mathcal A$ satisfies $N_{H^0_{\mathcal A}}(w)\subseteq O_{1,w}$ for every $w\in U$.

The embeddings of the unreserved parts $F_w^\circ$ must use every edge of
$F_{\rm bad}$ and no edge of $G_{\rm sel}[I]$, so that the unused physical rim edges
inside $I$ are those of $G_{\rm sel}[I]$ and every unused arc $x\to y$ with
$\operatorname{dist}_\pi(x,y)\le3d$ lies in $A_{\rm sel}^K$.
At each $w\in J$ they must use every vertex of $Z_w^*$ while avoiding
$O_{1,w}\cap I$. This leaves exactly $O_{1,w}\cap I$ as the type-$0$ spoke
neighbors of $w$ in $I$.
Lemma~\ref{lem:new:prescribed-edge-assignment} splits $E(F_{\rm bad})$ into
matchings $M_w$ at hubs $w\notin J$,
Lemma~\ref{lem:new:prescribed-positions} prescribes these matchings and the
sets $Z_w^{\rm req}$ as images of edges and vertices of $Q_w$, and
Lemma~\ref{lem:new:prescribed-embedding} embeds the rest of $Q_w$ greedily.
As in the greedy embedding of Keevash and
Staden~\cite[Section~9.2]{KeevashStaden2022}, the arcs chosen greedily lie on edges of the
random completion subgraph, the free images are completion spoke neighbors of the
hub (here of type $0$), some images are prescribed, and repeated free images are capped (here
by Lemma~\ref{lem:new:prescribed-embedding}). New here are the avoidance of $\mathcal A$ and the prescriptions forced by $I\cup J$ and by unused arcs outside $A_{\rm sel}^K$ whose endpoints are at $\pi$-distance at most $3d$.

\begin{localclaim}\label{clm:long:embedding}
For the fixed orientation, packing and path assignments above, there
are directed embeddings $\widehat\Phi_w:F_w^\circ\to\widehat D$ extending
$\Psi_w$ on $X_w$, with pairwise disjoint physical edge sets.
On the endpoints of each reserved path $P_{w,I_a}$ we have
\begin{equation*}
 \widehat\Phi_w(x_0^{w,I_a})=a,\qquad
 \widehat\Phi_w(x_{cd}^{w,I_a})=\pi^d(a)
 \quad(w\in U,\ I_a\in\mathcal I_w).
\end{equation*}
For the image set $Z_w:=\widehat\Phi_w\left(V(F_w)\setminus \bigcup_{I_a\in\mathcal I_w}V(P_{w,I_a})\right)$, we have, for every $w$,
\begin{equation*}
 Z_w\cap\bigl(Y_w\cup B_w\cup N_{H^0_{\mathcal A}}(w)\bigr)=\varnothing,
 \qquad E_{\rm phys}(\widehat\Phi_w(F_w^\circ))\cap E_{\rm phys}(R_{\mathcal A})=\varnothing.
\end{equation*}
Write $\Phi_w:=\widehat\Phi_w|_{V(Q_w)}$ and let $F_{\rm small}$ be the graph
on $V$ with edge set $\bigcup_{w\in U}E_{\rm phys}(\Phi_w(Q_w))$. Then
\begin{equation*}
\begin{gathered}
 \Delta(F_{\rm small})\le5\sqrt{10\nu}\,n,\qquad
 E(F_{\rm small}[I])=E(S[I])\setminus\bigl(E_V(\mathcal P)\cup E(G_{\rm sel})\bigr),\\
 Z_w\cap I=I\setminus(O_{1,w}\cup Y_w\cup B_w)\qquad(w\in J).
\end{gathered}
\end{equation*}
Moreover, $|V(Q_w)|\le10\nu n$ for every $w\in U$,
$\Delta(F_{\rm bad})\le2(\nu\epsilon+\lambda)n+48d$, and there are
matchings $M_w\subseteq\widehat D$ and sets $A_w$ with
$A_w^0\subseteq A_w\subseteq V(Q_w)$, for $w\in U$, such that
\begin{equation*}
\begin{gathered}
 \Phi_w(A_w)=\psi_w(A_w^0)\mathbin{\dot\cup}\partial M_w\mathbin{\dot\cup} Z_w^{\rm req},\qquad
 E(\Phi_w(Q_w[A_w]))=E(M_w),\\
 \bigl(\psi_w(A_w^0)\cup Z_w^{\rm req}\bigr)\cap O_{1,w}=\varnothing,\qquad
 M_w=\varnothing\quad(w\in J),\qquad
 E(F_{\rm bad})=\mathop{\dot\bigcup}_{w\in U}E_{\rm phys}(M_w)\subseteq E(F_{\rm small}),\\
 |\{(w,x):w\in U,\ x\in V(Q_w)\setminus A_w,\ \Phi_w(x)=v\}|
 \le\sqrt{10\nu}\,n+1\quad(v\in V).
\end{gathered}
\end{equation*}
\end{localclaim}
\begin{proof}
\paragraph{The subgraphs $Q_w$ still to be embedded.}
Set $m_{1,w}:=|\mathcal I_w|$ and $m_{2,w}:=|\mathcal X_w^2|$.
Let $q_w:=\sum_{I_a\in\mathcal X_w^2}|T_{w,I_a}|$,
$q_w^{\rm miss}:=dm_{2,w}-q_w$ and $h_w:=|\mathcal P_{2,w}^{\rm sel}|$.
Deleting the interiors of the paths reserved for completion,
the interiors of the maximal selected subpaths, and the assigned
cycle components gives, by
\eqref{eq:images:remainder-counts},
\begin{equation*}
\begin{split}
 |V(Q_w)|&=n-(cd-1)m_{1,w}-cq_w+h_w-\sum_r r a_{r,w},\qquad |A_w^0|=2m_{1,w}+m_{2,w}+q_w^{\rm miss}+h_w,\\
 e(Q_w)&=|V(Q_w)|-(m_{1,w}+h_w).
\end{split}
\end{equation*}
The set $A_w^0$ is independent, and $e(Q_w)\ge|V(Q_w)|-|A_w^0|$,
by Lemma~\ref{lem:images:residual-structure}.
Equation~\eqref{eq:profiles:long-interval-count} gives
$dm_{2,w}=a_wn\pm n^{3/4}$ and $dm_{1,w}=tn\pm n^{3/4}$.
By~\eqref{eq:images:full-selection-comparison}, \eqref{eq:family:long-component-counts}
and the identity $u_w=1-c(t+a_w)-(1-\nu)\sum_{r\in\mathcal R_w} f_{r,w}$, we have
$|V(Q_w)\setminus A_w^0|=(u_w-(t+a_w)/d)n+(c-1)q_w^{\rm miss}\pm(\lambda n+2(c+1/d)n^{3/4})$.
Now $\nu\le u_w\le2\nu$, $t+a_w\le1/c$ and
$q_w^{\rm miss}\le\lambda n/4$ by
\eqref{eq:family:long-missing-spokes}. Since the extended intervals
are disjoint, $m_{1,w}+m_{2,w}\le n/d$. Hence
\eqref{eq:images:partial-count-bounds} gives $|A_w^0|\le2n/d+\lambda n/2$, and the
hierarchy gives $\nu n/4\le|V(Q_w)|\le10\nu n$.

For the sets $E_w^{\rm end}$ in
Lemma~\ref{lem:images:residual-prescriptions},
\eqref{eq:profiles:long-start-count} gives
$|\{w:v\in E_w^{\rm end}\}|\le2n/d$.
A vertex $v$ lies in $B_w^{\rm miss}$ exactly when $vw\in E(H_{\rm rem}^K(\mathcal P))$, so
\eqref{eq:family:long-missing-spokes} gives
$|\{w\in U:v\in B_w^{\rm miss}\}|\le\lambda n/4$ for every $v\in V$.
Equation~\eqref{eq:images:multiplicity} therefore gives
$|\{w:v\in\psi_w(A_w^0)\}|\le2n/d+\lambda n/2\le2n/d+2\lambda n$.

\paragraph{Unused vertex images in $I$.}
By Lemma~\ref{lem:images:residual-prescriptions} and
\eqref{eq:images:occupied-intervals}, $Z_w^{\rm occ}$ contains every vertex of the
intervals in $\mathcal X_w^2$ and the rim endpoint of every spoke of $\mathcal P$ at $w$.
Thus $Z_w^*\subseteq(T_w^{\rm un}\cap I)\cup N_{H_{\rm rem}^0(\mathcal P)}(w)$.
This inclusion, \eqref{eq:preparation:long-unassigned-counts} and
$\Delta(H_{\rm rem}^0(\mathcal P))\le\lambda n$ give
\begin{equation}
\begin{aligned}
    |Z_w^*|&\le |T_w^{\rm un}\cap I| +d_{H_{\rm rem}^0(\mathcal P)}(w) \le2\nu|I|+\lambda n+2n^{3/4} &&(w\in J),\\
    |\{w\in J:v\in Z_w^*\}|&\le |\{w\in J:v\in T_w^{\rm un}\}|+d_{H_{\rm rem}^0(\mathcal P)}(v) \le2\nu|J|+\lambda n+2n^{3/4} &&(v\in V).
\end{aligned}
 \label{eq:family:long-inner-prescriptions}
\end{equation}

\paragraph{Required physical edges.}
Recall from Section~\ref{gls:shortest-permutation-cycle-and-separation-graph:separation-graph} that $F_{\pi,\le3d+1}$ joins the
pairs of vertices at $\pi$-distance at most $3d+1$, so $\Delta(F_{\pi,\le3d+1})\le6d+2\le48d$.
Every edge $\{x,y\}$ of $P$ outside $F_{\pi,\le3d+1}$ has
$\operatorname{dist}_\pi(x,y)>3d+1$, and hence, by the triangle inequality,
$\operatorname{dist}_\pi(x,y)$, $\operatorname{dist}_\pi(x,\pi^{-1}(y))$ and
$\operatorname{dist}_\pi(y,\pi^{-1}(x))$ all exceed $3d$.
Since $S[I]=S^0[I]$, we can classify each edge of $S[I]$ by its state in the initial
sample. By \eqref{item:orientation:balanced}, no edge of $P[I]$ was reversed, so $\widehat
D$ agrees with $D_{\rm raw}$ on $S[I]$.
Every edge of $P_0[I]-G_{\rm sel}[I]$ outside $F_{\pi,\le3d+1}$ therefore
lies in $E(G_{\rm un})$ or $\operatorname{phys}(L_R(\widehat D,\mathcal P))$, the set of
physical edges of the unused auxiliary arcs, because a completion edge outside
$F_{\pi,\le3d+1}$ lies in $G_{\rm sel}$ and an unused approximate-packing edge outside
$F_{\pi,\le3d+1}$ is the physical edge of an arc of $L_R(\widehat D,\mathcal P)$.
Any $x\to y\in E(D_{\rm rem})\setminus A_{\rm sel}^K$ with
$\operatorname{dist}_\pi(x,y)\le3d$ has $\{x,y\}\in E(F_{\pi,\le3d+1})$. Hence
\begin{equation*}
 E(F_{\rm bad})\subseteq E(G_{\rm un}[I])\cup
 \left(\operatorname{phys}(L_R(\widehat D,\mathcal P))\cap\binom I2\right)
 \cup E(F_{\pi,\le3d+1}).
\end{equation*}
Equation~\eqref{eq:preparation:long-unassigned-counts} bounds
$\Delta(G_{\rm un}[I])$ by $2\nu |I|+n^{3/4}$, and
Claim~\ref{clm:long:packing} gives $\Delta_{\rm phys}(L_R(\widehat D,\mathcal P))\le\lambda n$.
For sufficiently large $n$ we have $n^{3/4}\le\lambda n$.
Using $|I|\le\epsilon n$ for the edges inside $I$, and $\Delta(F_{\pi,\le3d+1})\le48d$
and $e(F_{\pi,\le3d+1})\le24dn$ for the other edges, we obtain
\begin{equation}
\begin{aligned}
 \Delta(F_{\rm bad})&\le2(\nu\epsilon+\lambda)n+48d
 \le C_0(\nu\epsilon+\lambda)n+C_0d,\\
 e(F_{\rm bad})&\le(\nu\epsilon^2+\lambda\epsilon)n^2+24dn
 \le C_0(\nu\epsilon^2+\lambda\epsilon)n^2+C_0dn.
\end{aligned}
 \label{eq:family:long-required}
\end{equation}
Moreover, $E(F_{\rm bad})\cap E_{\rm phys}(R_{\mathcal A})=\varnothing$.
Indeed, $\pi(I)=I$ and $\mathcal A[I\cup J]=\varnothing$ exclude
absorber rim edges inside $I$. Outside $I$, every type-$0$ absorber
arc $x\to y$ satisfies $\operatorname{dist}_\pi(x,y)>3d$.
For each type-$K$ absorber arc $x\to y$, the ordered physical edge
$x\to\pi(y)$ belongs to $A_{\rm sel}^{K}$, since its sampled
direction is preserved.
\paragraph{Assigning the required edges.}
Choosing $S$ and orienting its edges leaves the sampled spokes of $H_1^0$ unchanged. Thus
\eqref{eq:family:long-common-index} from Claim~\ref{clm:long:event} applies to the lists
below.
We apply Lemma~\ref{lem:new:prescribed-edge-assignment} with $F_{\rm bad}$,
$U\setminus J$, $a_E$, $a_E/16$, the lists
$(U\setminus J)\cap N_{H_1^0}(x)\cap N_{H_1^0}(y)$ and the forbidden sets
$(U\setminus J)\cap N_{H^0_{\mathcal A}}(v)$ playing the roles of $M$, $W$, $a$, $b$,
$\mathcal L(xy)$ and $\mathcal B(v)$. The lists have size at least
$2a_En-|J|\ge a_En$, and the forbidden sets have size at most
$\Delta(H^0_{\mathcal A})\le B_{\rm abs}\le a_En/16$, by the hierarchy. These bounds and
$\Delta(F_{\rm bad})\le a_En/16$, which follows from
\eqref{eq:family:long-required} and the hierarchy, verify its hypotheses. The lemma partitions
$E(F_{\rm bad})$ into matchings $M_w$ for $w\in U\setminus J$, each with at most
$\lceil4e(F_{\rm bad})/(a_En)\rceil\le\frac{4C_0}{a_E}(\nu\epsilon^2+\lambda\epsilon)n+\frac{4C_0d}{a_E}+1$
edges by \eqref{eq:family:long-required}. We set $M_w:=\varnothing$ for $w\in J$.
\paragraph{Permitted images of the free vertices.}
Let $D_1\subseteq\widehat D$ consist of the arcs whose physical edges
belong to $E_{\rm phys}(D_1^0)$. These are the edges initially
assigned type $0$ for completion whose endpoints have $\pi$-distance
greater than $3d$ and that remain in $S$, oriented as in
$\widehat D$. For each hub $w\in U$, let
$L_w:=O_{1,w}\setminus(I\cup N_{H^0_{\mathcal A}}(w))$.
Since $D_1$ inherits its directions from $D_1^0$, by~\eqref{item:orientation:balanced}, and
$\Delta(S\triangle S^0)\le\xi n$, we have
$|N_{D_1^0}^{\pm}(v)\setminus N_{D_1}^{\pm}(v)|\le\xi n$ for every $v\in V$.
By Claim~\ref{clm:long:event}, every $O_{1,w}$ is $\beta_{\rm raw}$-extending in
$D_1^0$. Lemma~\ref{lem:lists:deletion-bound}, with $D_1^0$, $D_1$, $O_{1,w}$, $L_w$,
$\beta_{\rm raw}$, $\epsilon n+B_{\rm abs}$ and $\xi n$
playing the roles of $D_0$, $D_1$, $O$, $L$, $\beta$, $z$ and $t$, shows that every $L_w$ is
$\beta_E$-extending in $D_1$, since
$|O_{1,w}\setminus L_w|\le|I|+B_{\rm abs}$ and
$\beta_{\rm raw}-\epsilon-B_{\rm abs}/n-2\xi\ge\beta_E$
by the hierarchy.
The physical edges of $D_1$ were assigned to completion. As no edge is assigned
both to completion and to approximate packing, none of them is a rim edge of
$\mathcal P$. Since $L_w\subseteq O_{1,w}$, we have $L_w\cap Z_w^{\rm occ}=\varnothing$.
We orient the edges of each $M_w$ as in $\widehat D$.

\paragraph{Completing the embedding.}
The bounds on $|A_w^0|$ and $|V(Q_w)|$ above,
\eqref{eq:family:long-inner-prescriptions} and the bound on $e(M_w)$ give, by the
hierarchy,
\begin{equation}
 8|A_w^0|+8e(M_w)+4|Z_w^{\rm req}|+10<\nu n/4\le|V(Q_w)|.
 \label{eq:family:long-position-capacity}
\end{equation}
The lower bound $\nu n/4$, which comes from $u_w\ge\nu$, provides the
room for these prescriptions.
Since $\partial M_w\subseteq O_{1,w}$ by the choice of the lists for $F_{\rm bad}$,
the identity $Z_w^{\rm occ}\cap O_{1,w}=\varnothing$ and the definition of $Z_w^*$
give $(\partial M_w\cup Z_w^{\rm req})\cap\Psi_w(X_w)=\varnothing$.
Since $M_w=\varnothing$ for $w\in J$ and $Z_w^{\rm req}=\varnothing$
for $w\in U\setminus J$, the three sets in
$P_w:=\psi_w(A_w^0)\mathbin{\dot\cup}\partial M_w
\mathbin{\dot\cup}Z_w^{\rm req}$ are disjoint.
For every $v\in V$, the number of hubs $w$ with $v\in P_w$ satisfies
\begin{equation}
 |\{w\in U:v\in P_w\}|\le C_0(n/d+\lambda n)
       +C_0(\nu\epsilon+\lambda)n+2n^{3/4}+\Delta(F_{\rm bad})
       \le10\nu n.
 \label{eq:family:long-augmented-occurrences}
\end{equation}
The bound $|\{w:v\in\psi_w(A_w^0)\}|\le2n/d+2\lambda n$ above and
\eqref{eq:family:long-inner-prescriptions} bound the numbers of hubs $w$ with
$v\in\psi_w(A_w^0)$ and $v\in Z_w^{\rm req}$, respectively.
Since the matchings $M_w$ partition $E(F_{\rm bad})$, at most
$d_{F_{\rm bad}}(v)$ hubs satisfy $v\in\partial M_w$.
The last inequality follows from \eqref{eq:family:long-required} and the hierarchy.

For each $w$, we apply Lemma~\ref{lem:new:prescribed-positions} with $Q_w$,
$A_w^0$, $V$, $\psi_w$, $M_w$ and $Z_w^{\rm req}$ playing the roles of $Q$, $A_0$,
$X$, $\psi$, $M$ and $Z$. Besides Lemmas~\ref{lem:images:residual-structure}
and~\ref{lem:images:residual-prescriptions}, its hypotheses use
\eqref{eq:family:long-position-capacity}, which gives \eqref{eq:new:late:S6}, and
the disjointness of the three target sets. The lemma gives $A_w\supseteq A_w^0$ and an
injection $\psi'_w$ extending $\psi_w$, with $\psi'_w(A_w)=P_w$ and
$E(\psi'_w(Q_w[A_w]))=E(M_w)$.
We then apply Lemma~\ref{lem:new:prescribed-embedding} with $10\nu$, $\beta_E$,
$D_1$, $\widehat D$, $U$, $L_w$ and $\psi'_w$ playing the roles of $\delta$,
$\beta$, $D$, $D^*$, $W$, $L_w$ and $\phi_w$, and with $(V,E_{\rm phys}(R_{\mathcal A}))$ as
the graph that new edges must avoid. Besides the hierarchy and the facts
above, its hypotheses use $|V(Q_w)|\le10\nu n$,
$\Delta((V,E_{\rm phys}(R_{\mathcal A})))\le B_{\rm abs}\le10\nu n$,
\eqref{eq:family:long-augmented-occurrences} and the fact that the
prescribed edge images are the pairwise edge-disjoint matchings $M_w$.
Denote the embeddings given by the lemma by $\Phi_w$. They satisfy
\begin{equation*}
 \Delta(F_{\rm small})\le5\sqrt{10\nu}\,n,\qquad
 |\{(w,x):w\in U,\ x\in V(Q_w)\setminus A_w,\ \Phi_w(x)=v\}|
 \le\sqrt{10\nu}\,n+1 \quad(v\in V).
\end{equation*}

By \eqref{eq:images:occupied-intervals}, $X_w\cap V(Q_w)=A_w^0$, where $\Phi_w$
and $\Psi_w$ agree. The added prescribed images and the free images in $L_w$
avoid $\Psi_w(X_w)$, so $\widehat\Phi_w:=\Phi_w\cup\Psi_w$ is injective on
$V(F_w^\circ)$. The selected subpaths, assigned cycle components and $Q_w$
partition $E(F_w^\circ)$, and their vertex sets cover $V(F_w^\circ)$, so
$\widehat\Phi_w$ embeds $F_w^\circ$ in $\widehat D$. The embeddings for distinct
$w$ have disjoint physical edge images: the wheels of $\mathcal P$ are
physical-edge-disjoint (Claim~\ref{clm:long:packing}), the edge images of the
$\Phi_w$ are physical-edge-disjoint by
Lemma~\ref{lem:new:prescribed-embedding}(ii), and the $\Phi_w$ use only edges of
$F_{\rm bad}\subseteq P_0$ and of $D_1$, which are not rim edges of $\mathcal P$.
By Lemma~\ref{lem:images:residual-prescriptions}, the endpoints of each path
$P_{w,I_a}$ have the asserted images.

The packing uses only edges assigned to approximate packing, whereas $A$
consists of edges assigned to completion. The matchings $M_w$ avoid
$E_{\rm phys}(R_{\mathcal A})$, as $F_{\rm bad}$ does, and the other edges of $\Phi_w(Q_w)$ avoid it by
Lemma~\ref{lem:new:prescribed-embedding}(ii). Thus
$E_{\rm phys}(\widehat\Phi_w(F_w^\circ))\cap E_{\rm phys}(R_{\mathcal A})=\varnothing$.
The images $Z_w^{\rm occ}\supseteq\psi_w(A_w^0)$ and $Z_w^{\rm req}$ avoid
$O_{1,w}\supseteq N_{H^0_{\mathcal A}}(w)$, and $\partial M_w$ and the free
images avoid $N_{H^0_{\mathcal A}}(w)$ by the forbidden sets and the definition of
$L_w$, respectively. Thus $\widehat\Phi_w(V(F_w^\circ))\cap N_{H^0_{\mathcal A}}(w)=\varnothing$.
The vertices of $F_w$ outside the paths $P_{w,I_a}$ are mapped into the sets
$I'\cup\{I'^+\}$ with $I'\in\mathcal X_w^2$, into $\overline X_w$ (which contains the rim
endpoints of the type-$0$ spokes of $\mathcal P$ at $w$, the endpoints of $M_w$ and the free
images), or into $Z_w^{\rm req}\subseteq I\setminus(Y_w\cup B_w)$. All these sets
avoid $Y_w\cup B_w$, so $Z_w\cap(Y_w\cup B_w)=\varnothing$.

The embeddings $\Phi_w$ use every prescribed matching edge, so
$E(F_{\rm bad})\subseteq E(F_{\rm small})$. In particular, they use every edge of
$E(P_0[I])\setminus E(G_{\rm sel}[I])$. No matching uses an edge of
$G_{\rm sel}[I]$. Indeed, on $I$ the orientation is the sampled one, so a
type-$0$ edge of $G_{\rm sel}[I]$ has endpoints at $\pi$-distance greater
than $3d$, and a type-$K$ edge there has its arc in $A_{\rm sel}^K$.
Every other edge embedded by $\Phi_w$ has a free endpoint outside $I$.
This gives the asserted equality for $E(F_{\rm small}[I])$.
For $w\in J$, the matching $M_w$ is empty and
$Z_w^{\rm occ}\cap O_{1,w}=\varnothing$. Of these occupied images,
precisely those outside $Y_w\cup B_w$ belong to $Z_w$. The additional
prescribed images in $I$ form the set $Z_w^*$.
Since the free images lie outside $I$, this gives
$Z_w\cap I=I\setminus(O_{1,w}\cup Y_w\cup B_w)$.
\end{proof}
\subsubsection*{The residual graph and completion}
Claim~\ref{clm:long:residual} builds from the unused arcs a marked completion
host that satisfies the conditions of
Proposition~\ref{prop:completion:marked-construction}.
Fix the orientation $\widehat D$ of Claim~\ref{clm:long:packing} and the
embeddings $\widehat\Phi_w$ and matchings $M_w$ of Claim~\ref{clm:long:embedding}.
Let
$Q:=\widehat D-\bigcup_{w\in U}E(\widehat\Phi_w(F_w^\circ))$.
For $w\in U$, the completion intervals $\mathcal X_w^1$ have union $Y_w$
and terminal successor set $B_w$. Recall that $h_K(v)=|\{w\in U:v\in Y_w\}|$.
With $Z_w$ determined by $\widehat\Phi_w$, let $S_w:=V\setminus(Z_w\cup B_w)$.
By Claim~\ref{clm:long:embedding}, $Z_w\cap B_w=\varnothing$, so
$V=Z_w\mathbin{\dot\cup}S_w\mathbin{\dot\cup}B_w$.
In the random completion subgraph $\mathcal B$, the marked spoke neighbors of $w$
form $Y_w$, and its unmarked spoke neighbors form
$O_{1,w}=\{x\in \overline X_w:B_{w,x}=\mathrm o_1\}$.

\begin{localclaim}\label{clm:long:residual}
Then $Y_w\subseteq S_w$ and
\begin{equation}\label{eq:new:orientation-and-types:O4}
 \begin{gathered}
 d_Q^+(v)=|\{w:v\in S_w\}|,\qquad
 d_Q^+(v)-d_Q^-(v)=h_K(v)-h_K(\pi^{-1}(v))\quad(v\in V),\\
 |S_w|=c|Y_w|\quad(w\in U).
 \end{gathered}
\end{equation}
There exists a physically injective marked completion host
$\mathcal R=(R^0,R^K,H^0,H^K)$ on $(P,V,U,\pi)$, with separation
parameter $d$, satisfying
\begin{equation*}
\begin{gathered}
 \{(x,y):x\to y\in E(R^0)\}
 \cup\{(x,\pi(y)):x\to y\in E(R^K)\}=E(Q),\\
 N_{H^K}(w)=Y_w,\quad N_{H^0}(w)=S_w\setminus Y_w\quad(w\in U).
\end{gathered}
\end{equation*}
The marked completion host $\mathcal R$ is marked $c$-wheel-divisible, contains
$\mathcal A$ and satisfies $\mathcal R[I\cup J]=\mathcal B[I\cup J]$.
Moreover,
$\Delta_*\bigl((\mathcal R-\mathcal A)\triangle\mathcal B\bigr)\le2t_{\rm prep}n$,
where $\Delta_*$ is the larger of the maximum auxiliary and physical
incidence degrees of the typed symmetric difference.
\end{localclaim}
\begin{proof}
\paragraph{Degree identities.}
Recall that $Z_w$ consists of the images of vertices outside all
reserved paths $P_{w,I_a}$, $I_a\in\mathcal I_w$.
Claim~\ref{clm:long:embedding} gives $Y_w\cap Z_w=\varnothing$.
The terminal successors form $B_w$. Since the extended intervals $I'\cup\{I'^+\}$ for $I'\in\mathcal X_w^1$ are pairwise disjoint and $I'^+\notin I'$, these successors lie outside $Y_w$. Thus
$Y_w\subseteq V\setminus(Z_w\cup B_w)=S_w$.
The embedded subgraph $\widehat\Phi_w(F_w^\circ)$ uses one incoming
and one outgoing edge at every vertex of $Z_w$, only an incoming edge
at each start $a$, and only an outgoing edge at each terminal
successor $\pi^d(a)$. Fix $v\in V$. For $w\in U$, since $\widehat\Phi_w$ is injective, $\widehat\Phi_w(F_w^\circ)$
uses an outgoing edge at $v$, and then exactly one, if and only if $v\in Z_w\cup B_w$, and an incoming edge
at $v$, and then exactly one, if and only if $v\in Z_w$ or $v$ is the start of an
interval in $\mathcal I_w$. The copies $\widehat\Phi_w(F_w^\circ)$, $w\in U$, have
pairwise disjoint physical edge sets (Claim~\ref{clm:long:embedding}), $\widehat D$
has indegree and outdegree $m$, and $|U|=m$. Hence
$d_Q^+(v)=m-|\{w\in U:v\in Z_w\cup B_w\}|=|\{w\in U:v\in S_w\}|$. Moreover, as $Z_w$,
$Y_w$ and $B_w$ are pairwise disjoint and the starts lie in $Y_w$, the hub $w$
contributes $1$ to $d_Q^+(v)-d_Q^-(v)$ if $v$ is the start of an interval in
$\mathcal I_w$, $-1$ if $v\in B_w$, and $0$ otherwise. As every cycle of $\pi$ is
longer than $10d$ and the extended intervals at $w$ are disjoint, $v$ is the start of
an interval in $\mathcal I_w$ if and only if $v\in Y_w$ and $\pi^{-1}(v)\notin Y_w$,
and $v\in B_w$ if and only if $v\notin Y_w$ and $\pi^{-1}(v)\in Y_w$. So the hub $w$
contributes $\mathbf1_{\{v\in Y_w\}}-\mathbf1_{\{\pi^{-1}(v)\in Y_w\}}$, and summing
over $w$ gives the second identity at $v$ in \eqref{eq:new:orientation-and-types:O4}.
The second identity is the key step for the types: if exactly $f_K(y)$ of the
arcs of $Q$ entering each $y$ receive type $K$, then the auxiliary in- and
outdegrees agree at every vertex, and no arc has to be reversed. Keevash and Staden instead delete some of their sampled intervals
so that both sides of the corresponding identity
vanish~\cite[Section~4]{KeevashStaden2022}.
Each reserved path assigned to $I_a\in\mathcal I_w$ has $c|I_a|$ edges.
The intervals partition $Y_w$ and the paths are vertex-disjoint, so
the paths have $c|Y_w|+|\mathcal I_w|$ vertices in total. The embedding maps the vertices outside
these paths injectively onto $Z_w$, so $|B_w|=|\mathcal I_w|$ gives $|Z_w|=n-c|Y_w|-|B_w|$.
Now $Z_w\cap B_w=\varnothing$ by Claim~\ref{clm:long:embedding}, so
$S_w=V\setminus(Z_w\cup B_w)$ has size $c|Y_w|$, as claimed.

Define the current bipartite graph $H:=H^0\mathbin{\dot\cup}H^K$ by
$N_{H^K}(w):=Y_w$ and $N_{H^0}(w):=S_w\setminus Y_w$,
with respective types $K$ and $0$. Since
$\pi(Y_w)\subseteq Y_w\cup B_w$, we have $(S_w\setminus Y_w)\cap\pi(Y_w)=\varnothing$.

\paragraph{The marked arc set and the marked completion host.}
Let $M_0:=E(Q)\cap A_{\rm sel}^K$ and
\begin{equation*}
 h_{\rm small}:=5\sqrt{10\nu}\,n,\qquad q_d:=12d+4,
 \qquad L_{\rm sel}:=\xi n+h_{\rm small}+q_d.
\end{equation*}
For fixed $y\in V$, at most $6d+1\le q_d$ vertices $x$ fail the condition
$\operatorname{dist}_\pi(x,\pi^{-1}(y))>3d$ in the definition of $A_{\rm sel}^K$. For every
other $x$, the arc $x\to y$ belongs to $M_0$ exactly when it belongs to
$E(D_{\rm sel,raw}^K)$, unless $\{x,y\}$ is an edge of $S\triangle S^0$ or $F_{\rm small}$,
since edges sampled for completion keep their sampled directions
by~\eqref{item:orientation:balanced} and the approximate packing uses none of them. These
two graphs have degrees at $y$ at most $\xi n$ and $h_{\rm small}$, respectively. Hence $|d^-_{M_0}(y)-d^-_{D_{\rm
sel,raw}^K}(y)|\le L_{\rm sel}$. By \eqref{eq:preparation:long-selected-indegrees},
$d^-_{M_0}(y)=mt\pm(n^{3/4}+L_{\rm sel})$ for every $y\in V$. Together with
\eqref{eq:family:final-marked-count}, this proves
\begingroup\displaywidowpenalty=10000
\begin{equation}
 \max_v|d^-_{M_0}(v)-f_K(v)|
 \le n^{3/4}+n^{3/5}+L_{\rm sel}
 \le C(\sqrt\nu+\sqrt\xi+\lambda)n+O_c(d)+o(n).
 \label{eq:family:marked-degree-error}
\end{equation}\endgroup
Here $C$ is an absolute constant.
Set $\rho_{\rm flex}:=\varrho_*t/16$, and let $A_{\rm phys}$ be the
graph of physical rim edges of $\mathcal A$.
Let $A_{\rm flex}$ consist of the arcs $x\to y$ of $Q$ with
$x\notin I$, $\{x,y\}\notin E(A_{\rm phys})$,
$\operatorname{dist}_\pi(x,y)>3d$ and $\operatorname{dist}_\pi(x,\pi^{-1}(y))>3d$. These arcs satisfy the distance condition for both the type-$0$
and type-$K$ auxiliary representations. The arcs of $D_{\rm sel,raw}^K$ and
$D_{\rm sel,raw}^0$ that belong to $A_{\rm flex}$ lie in
$A_{\rm flex}\cap M_0$ and
$A_{\rm flex}\setminus M_0$, respectively. Their indegree bounds give,
at every head,
\begin{equation}
 \min\{d^-_{A_{\rm flex}\cap M_0}(v),
            d^-_{A_{\rm flex}\setminus M_0}(v)\}
 \ge\min\{mt,ms\}-n^{3/4}-L_{\rm sel}
       -|I|-\Delta(A_{\rm phys})-q_d.
 \label{eq:family:long-flexible-availability}
\end{equation}
Here the two distance conditions on $A_{\rm flex}$ exclude tails within $\pi$-distance $3d$
of $v$ or of $\pi^{-1}(v)$, at most $2(6d+1)\le q_d$ tails in total.
Since $s=(c-1)t\ge t$, $m\ge\varrho_*n/4$ and
$|I|\le\epsilon n\le\varrho_*tn/100$, the hierarchy gives both
\begin{equation*}
 n^{3/4}+n^{3/5}+L_{\rm sel}\le\rho_{\rm flex}n,
 \qquad
 \Delta(A_{\rm phys})+q_d\le\rho_{\rm flex}n.
\end{equation*}
The right-hand side of
\eqref{eq:family:long-flexible-availability} is then at least
$(4-1-1-4/25)\rho_{\rm flex}n>\rho_{\rm flex}n$.

Set $\eta_{\rm mark}:=n^{-1}\max\{1,\max_v|d_{M_0}^-(v)-f_K(v)|\}$. By
\eqref{eq:family:marked-degree-error} and the display above,
$0<\eta_{\rm mark}\le\rho_{\rm flex}$. We apply
Lemma~\ref{lem:new:marked-indegree-correction} with $Q$, $A_{\rm flex}$,
$\rho_{\rm flex}$, $\eta_{\rm mark}$ and $f_K$ playing the roles of $P$, $A$,
$\rho$, $\eta$ and $f$. It gives $M\subseteq E(Q)$ with $d_M^-(y)=f_K(y)$ for
every $y\in V$ and $M\triangle M_0\subseteq A_{\rm flex}$. Every arc keeps its
direction in $Q$. The graph of physical edges whose types change has maximum
degree at most $r_{\rm type}:=(1+2/\rho_{\rm flex})\eta_{\rm mark}n+1$. By
\eqref{eq:family:marked-degree-error},
$r_{\rm type}\le C'((\sqrt\nu+\sqrt\xi+\lambda)n+d)+o(n)$ with
$C'=C'(c,\varrho_*,t)$.

Define the auxiliary arc graphs by
\begin{equation*}
 E(R^0):=E(Q)\setminus M,\qquad
 E(R^K):=\{x\to\pi^{-1}(y):x\to y\in M\},
\end{equation*}
and let $\mathcal R:=(R^0,R^K,H^0,H^K)$. For each arc $x\to y$ of $Q$,
the corresponding arc in $R^0$ or $R^K$ has physical image $\{x,y\}$.
Since $Q$ is an orientation of a simple graph, these images are pairwise
distinct, so $\mathcal R$ is physically injective. At each $v\in V$, the marked indegree is
\begin{equation*}
 d_{R^K}^-(v)=d_M^-(\pi(v))=h_K(v)=d_{H^K}(v),
\end{equation*}
and the total auxiliary indegree satisfies
\begin{equation*}
 \begin{aligned}
 d_R^-(v)&=d_Q^-(v)-d_M^-(v)+d_M^-(\pi(v))\\
 &=d_Q^-(v)-h_K(\pi^{-1}(v))+h_K(v)
 =d_Q^+(v)=d_R^+(v)=d_H(v).
 \end{aligned}
\end{equation*}
The last equalities use \eqref{eq:new:orientation-and-types:O4}
and the fact that shifting heads does not change outdegrees.
At each hub, $|S_w|=c|Y_w|$ gives
$d_{H^0}(w)=(c-1)d_{H^K}(w)$. Thus the balance differences $a^+,a^-,a^K,a^{\rm hub}$ of
Definition~\ref{def:marked-wheel-divisibility} vanish, so $\mathcal R$ is marked
$c$-wheel-divisible.

Figure~\ref{fig:preparation:marked-head-target} shows how the type of an arc
$x\to y$ of $Q$ determines its head in the auxiliary rim digraph.
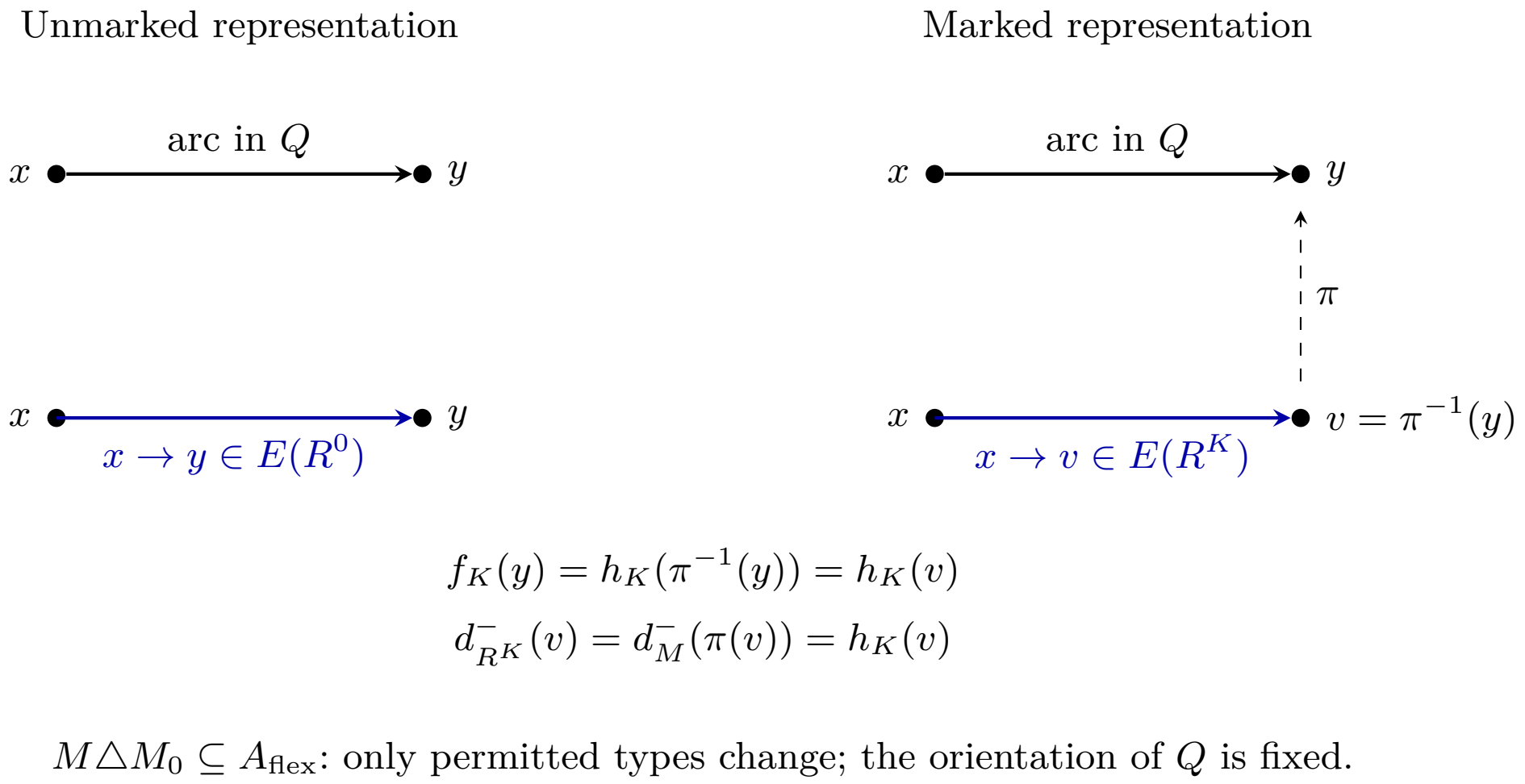
\begin{figure}[htbp]
\centering
\begin{tikzpicture}[x=1cm,y=1cm,font=\small,>=stealth,
 dot/.style={circle,fill=black,inner sep=1.5pt},
 first/.style={blue!65!black,thick},
 second/.style={red!70!black,thick,dashed},
 shared/.style={green!35!black,very thick},
 spoke/.style={black!45,thin},
 tag/.style={fill=white,inner sep=1pt,font=\scriptsize}]

\node at (1.5,3.2) {Unmarked representation};
\node at (8.7,3.2) {Marked representation};
\foreach \offset in {0,7.2} {
 \begin{scope}[xshift=\offset cm]
  \node[dot,label=left:$x$] (x) at (0,2) {};
  \node[dot,label=right:$y$] (y) at (3,2) {};
  \draw[->,thick] (x)--node[above] {arc in $Q$} (y);
  \node[dot,label=left:$x$] (xa) at (0,0) {};
 \end{scope}
}
\node[dot,label=right:$y$] (y0) at (3,0) {};
\draw[->,first] (0,0)--node[below] {$x\to y\in E(R^0)$} (y0);
\node[dot,label={right:$v=\pi^{-1}(y)$}] (v) at (10.2,0) {};
\draw[->,first] (7.2,0)--node[below] {$x\to v\in E(R^K)$} (v);
\draw[->,dashed] (10.2,.3)--node[right] {$\pi$} (10.2,1.7);
\node[align=center] at (5.3,-1.55)
 {$f_K(y)=h_K(\pi^{-1}(y))=h_K(v)$\\[5pt]
  $d_{R^K}^-(v)=d_M^-(\pi(v))=h_K(v)$};
\node[align=center] at (5.3,-2.8)
 {$M\triangle M_0\subseteq A_{\rm flex}$:\ only permitted types change; the orientation of $Q$ is fixed.};

\end{tikzpicture}
\caption{An arc $x\to y$ of $Q$ contributes to the indegree of $y$ in $R^0$
if it is unmarked, and to the indegree of $\pi^{-1}(y)$ in $R^K$ if it is marked.
The dashed arrow indicates $\pi$.}
\label{fig:preparation:marked-head-target}
\end{figure}

\paragraph{Separation, the protected graph and $\mathcal A$.}
Let $x\to y\in E(Q)$ with $\operatorname{dist}_\pi(x,y)\le3d$. Any such arc of $D_{\rm rem}$
outside $A_{\rm sel}^K$ has its physical edge in $F_{\rm bad}$, and that edge is used
by the embeddings $\Phi_w$ (Claim~\ref{clm:long:embedding}).
Since $Q\subseteq D_{\rm rem}$, it follows that $x\to y\in E(Q)\cap A_{\rm sel}^K=M_0$. This
arc lies outside $A_{\rm flex}$, so $M\triangle M_0\subseteq A_{\rm flex}$ ensures that it
remains in $M$. Hence every arc of $R^0$, whose arc set is $E(Q)\setminus M$, has its
endpoints at $\pi$-distance greater than $3d$.
Every arc $x\to\pi^{-1}(y)$ of $R^K$ comes from an arc $x\to y$ of
$M\subseteq M_0\cup A_{\rm flex}$, so $\operatorname{dist}_\pi(x,\pi^{-1}(y))>3d$ by
the definitions of $M_0$ and $A_{\rm flex}$. The physical images of all rim arcs
are edges of $S\subseteq P$. With the spoke graphs above, $\mathcal R$ is
therefore a marked completion host on $(P,V,U,\pi)$ with separation parameter $d$.

Since $\pi(I)=I$, a marked arc has both auxiliary endpoints in $I$
if and only if its physical endpoints lie in $I$.
By Claim~\ref{clm:long:embedding}, the unused physical rim edges inside $I$
are exactly $E(G_{\rm sel}[I])$. Since $J_{\rm or}$ avoids $E(P[I])$ and
every arc of $A_{\rm flex}$ has its tail outside $I$, these edges retain
their sampled directions and assigned types. These two conditions are used here
because Proposition~\ref{prop:completion:marked-construction} requires
$\mathcal R[I\cup J]=\mathcal B[I\cup J]$ with directions and types. An ordinary completion
host has neither directions nor types.
For $w\in J$, Claim~\ref{clm:long:embedding} gives
$Z_w\cap I=I\setminus(O_{1,w}\cup Y_w\cup B_w)$.
Since $O_{1,w}$ is disjoint from the extended completion intervals and
$N_{H^0}(w)=V\setminus(Z_w\cup B_w\cup Y_w)$, we get
$N_{H^0}(w)\cap I=O_{1,w}\cap I$. Since
$H^K=H_{\mathcal B}^K$, we obtain
$\mathcal R[I\cup J]=\mathcal B[I\cup J]$.

We\phantomsection\label{gls:directed-physical-arcs-allowed-by-separation} call the ordered physical edge of a typed arc its \emph{physical arc}.
Thus the physical arc of a type-$0$ arc $x\to y$ is $x\to y$, and that of a type-$K$ arc
$x\to y$ is $x\to\pi(y)$ (Definition~\ref{gls:physical-image}).
By Claim~\ref{clm:long:embedding}, no physical rim edge of $\mathcal A$ and, at
each $w$, no vertex of $N_{H^0_{\mathcal A}}(w)\subseteq O_{1,w}$ is used. Hence the
physical arcs of $\mathcal A$ lie in $Q$, its type-$0$ spokes lie in $H^0$, and its
marked spokes lie in $H^K=H_{\mathcal B}^K$. Its arcs keep their sampled directions, as the edges of $A$ were assigned to completion
and $E(J_{\rm or})\subseteq E(G_{\rm un})$, and their types, as $A_{\rm flex}$ avoids $A_{\rm phys}$ and the
physical arcs of its type-$K$ arcs lie in $M_0$.
Thus $\mathcal A\subseteq\mathcal R$ with its original directions and types.

\paragraph{Changes in rim and spoke incidences.}
Let $D_{\rm rim}$ be the typed symmetric difference of the rim
graphs of $\mathcal R$ and $\mathcal B$. By
\eqref{eq:physical:degree-comparison} and the physical injectivity of
$\mathcal R$ and $\mathcal B$, a set of physical edges of maximum degree $h$, each the physical
image of an arc of exactly one of $\mathcal R$ and $\mathcal B$, contributes at most $2h$ to $\Delta_*(D_{\rm rim})$.
A retyping of arcs whose physical edges have maximum degree $h$ contributes at most $4h$, since both the old
and the new typed arc enter the symmetric difference. In particular,
when an arc $x\to y$ of $Q$ is reassigned from type $0$ to type $K$,
its auxiliary head changes from $y$ to $\pi^{-1}(y)$.
The following table groups the changed rim arcs by their
original sampling states and the marked-type correction.
The distance exclusions concern physical arcs $x\to y$ with
$\operatorname{dist}_\pi(x,y)\le3d$ or
$\operatorname{dist}_\pi(x,\pi^{-1}(y))\le3d$.

\begin{equation*}
\begin{array}{c|c}
\text{source of changed rim arcs}&\text{bound}\\\hline
S\triangle S^0&2\xi n\\
F_{\rm small}&2h_{\rm small}\\
G_{\rm un}&2(2\nu n+n^{3/4})\\
\text{unused rim arcs in }L_R(\widehat D,\mathcal P)&2\lambda n\\
\text{edges excluded by the distance conditions}&2q_d\\
\text{marked-type correction}&4r_{\rm type}.
\end{array}
\end{equation*}

Let $D_H^0:=H^0\triangle H_1^0$, viewed as a bipartite graph
whose edges have type $0$. The additional type-$0$ spokes satisfy $E(H^0)\setminus E(H_1^0)\subseteq E(H_{\rm un}^{\rm raw})\cup E(H_{\rm rem}^0(\mathcal P))$.
To see the inclusion, take $vw\in E(H^0)\setminus E(H_1^0)$. Then $v\in S_w\setminus Y_w$
and $v\notin O_{1,w}$. The vertices and terminal successors of the approximate-packing
intervals lie in $Z_w$ by \eqref{eq:images:occupied-intervals} and the disjointness of the
paths assigned to the two interval families. Thus $v$ lies in no interval of either color.
If $v\notin T_w^{\rm un}$, then $v\in \overline X_w$ and $B_{w,v}=\mathrm o_2$ by the definition of $T_w^{\rm un}$ and the exclusion of $O_{1,w}$. Thus $\sigma_{\mathcal X}(vw)=\mathrm o_2$. The packing left this spoke unused, since otherwise its rim endpoint $v$ would
be in $Z_w$. Hence $vw\in E(H_{\rm rem}^0(\mathcal P))$. The union on the right has maximum
degree at most $(2\nu+\lambda)n+2n^{3/4}$.
If $vw\in E(H_1^0)\setminus E(H^0)$, then $v\in O_{1,w}$, which avoids
$Y_w\cup B_w$ and $Z_w^{\rm occ}$, so $v\in Z_w$ is an image under $\Phi_w$.
At each hub $w$ there are at most $|V(Q_w)|\le10\nu n$ such images. At each
vertex $v$, there are at most $\Delta(F_{\rm bad})$ assigned matching endpoints
and at most $\sqrt{10\nu}\,n+1$ free images, and all other prescribed images
avoid $O_{1,w}$, by Claim~\ref{clm:long:embedding}. Hence
\begin{equation}
 \Delta(D_H^0)
 \le(2\nu+\lambda)n+2n^{3/4}
 +\max\{10\nu n,\Delta(F_{\rm bad})+\sqrt{10\nu}\,n+1\}.
 \label{eq:family:long-spoke-discrepancy}
\end{equation}
Adding the bounds in the table and \eqref{eq:family:long-spoke-discrepancy}
gives, for $C_*=C_*(c,C_0,\varrho_*,t)$ independent of
$\nu,d,L_{\rm cut},\lambda,\xi$,
\begin{equation*}
 \Delta_*(D_{\rm rim}\cup D_H^0)
 \le C_*\bigl((\sqrt\nu+\sqrt\xi+\lambda+1/d)n+d\bigr)+o(n).
\end{equation*}
The hierarchy and the bounded size of $\mathcal A$ give, for
sufficiently large $n$,
\begin{equation*}
 \Delta_*\bigl((\mathcal R-\mathcal A)\triangle\mathcal B\bigr)
 \le\Delta_*(D_{\rm rim}\cup D_H^0)+\Delta_*(\mathcal A)
 \le t_{\rm prep}n.
\end{equation*}
\end{proof}
\paragraph{Completing the reserved paths.}
We apply Proposition~\ref{prop:completion:marked-construction}
to the marked completion host $\mathcal R$ of Claim~\ref{clm:long:residual}.
By the disjointness of the extended intervals at each hub, Claim~\ref{clm:long:residual} and the definition of $S_w$, the families
$(\mathcal I_w)$ and the sets $(S_w)$ form an interval assignment on $(V,U,\pi)$
with spoke graphs $H^0,H^K$: the extended intervals in each $\mathcal I_w$
are pairwise disjoint, $Y_w\subseteq S_w$ and $S_w\cap B_w=\varnothing$. As
$\mathcal R$ is physically injective, Lemma~\ref{lem:reconstruction:paths} applies
to $\mathcal R$ and its marked $c$-wheel decomposition.
For each $w\in U$ and $x\in Y_w$, the unique wheel of this decomposition
containing the marked spoke $xw$ gives a directed path in $Q$ from $x$ to
$\pi(x)$. By Lemma~\ref{lem:reconstruction:paths}, these paths concatenate
along each interval $I_a\in\mathcal I_w$ into a path of length $cd$ from
$a$ to $\pi^d(a)$. Write $Q_{w,I_a}$ for its underlying undirected path.
By Claim~\ref{clm:long:embedding}, $a$ and $\pi^d(a)$ are the images of
$x_0^{w,I_a}$ and $x_{cd}^{w,I_a}$ under $\widehat\Phi_w$, so
$\widehat\Phi_w(V(F_w^\circ))$ consists of $Z_w$ and the images of the endpoints of all
the reserved paths at $w$.
For fixed $w$ the paths $Q_{w,I_a}$ are vertex-disjoint and satisfy
$\bigcup_{I_a\in\mathcal I_w}V(Q_{w,I_a})=S_w\cup B_w=V\setminus Z_w$, so
$V(Q_{w,I_a})\cap\widehat\Phi_w(V(F_w^\circ))=\{a,\pi^d(a)\}$.
The restriction of $\widehat\Phi_w$ to the endpoints of $P_{w,I_a}$
extends to a path isomorphism $P_{w,I_a}\to Q_{w,I_a}$, and $P_{w,I_a}$
meets $F_w^\circ$ only in its endpoints. The union of these isomorphisms with
$\widehat\Phi_w$ is therefore a spanning embedding $\widehat\Phi_w^+:F_w\to S$.

The embedded copies $\widehat\Phi_w(F_w^\circ)$ have pairwise disjoint physical
edge sets by Claim~\ref{clm:long:embedding}. The paths use exactly the remaining
physical rim edges, once each, by Lemma~\ref{lem:reconstruction:paths}
and physical injectivity.
These two physical edge sets partition $E(S)$, so $E(S)=\mathop{\dot\bigcup}_{w\in U} E\bigl(\widehat\Phi_w^+(F_w)\bigr)$.
This is the required decomposition.

Claims~\ref{clm:long:packing}--\ref{clm:long:residual} apply to every
permitted $S$ with $A=E_{\rm phys}(R_{\mathcal A})$ fixed on this outcome. Let $\mathcal G$ be the
event that $S^0$ contains a set $A\subseteq E(S^0)$ of size at most
$B_{\rm abs}$ such that every corrected graph $S$ permitted for this
$A$ has the asserted decomposition.
Every outcome in $\mathcal E_{\rm long}$ gives an underlying graph $S^0$
in $\mathcal G$. Since $S^0$ includes each edge of $P$ independently
with probability $\varrho$, we obtain
$\Pr_{S^0}(\mathcal G)\ge\Pr(\mathcal E_{\rm long})\ge1-\chi-n^{-10}$.
This proves the proposition.
\end{proof}

\section{Proof of Lemma~\ref{lem:family:single-copy}}
\label{sec:family:single-copy-proof}

Lemma~\ref{lem:family:single-copy} is used in the proof of
Theorem~\ref{thm:family:fixed-set} to remove a copy of each factor of the small
classes, one at a time. Keevash and Staden embed such factors one by one with the
blow-up lemma in a typical digraph~\cite[Lemma~9.2]{KeevashStaden2022}. Their lemma is
not available here, as Lemma~\ref{lem:family:single-copy} does not assume that $G$ is
typical. Instead, we apply the ordinary or the long-cycle preparation proposition
(Proposition~\ref{prop:family:ordinary-preparation} or~\ref{prop:family:long-preparation}) to $G$ and $D/2$ copies of $F$. Then $\varrho=1$,
so $S^0=G$ with probability one, $S:=G$ satisfies the conditions of the proposition, and
the resulting decomposition of $G$ contains the required copy.
For large $n$, Lemma~\ref{lem:family:single-copy} also follows from the solution of
El-Zahar's conjecture~\cite{ElZahar1984} for large graphs by
Abbasi~\cite{Abbasi1998}, since $\sum_i\lceil r_i/2\rceil\le\vartheta n\le D$ by
Proposition~\ref{prop:four:lower} and $\vartheta\ge1/2$, where $r_1,r_2,\ldots$ are the
lengths of the cycles of $F$.

\begin{proof}[Proof of Lemma~\ref{lem:family:single-copy}]
We may assume $\vartheta+\alpha<1$. Let $L_{\rm cut}$ be the integer $L_{\rm cut}$ given by
Proposition~\ref{prop:family:long-preparation} when $\alpha$, $1/2$ and $1$ play the
roles of $\alpha_0$, $\varrho_*$ and $\epsilon_{\max}$. Let $n_0$ be the maximum of $2$
and the order thresholds of Proposition~\ref{prop:family:long-preparation} with these
parameters and of Proposition~\ref{prop:family:ordinary-preparation} with $r$,
$1/(2L_{\rm cut})$, $\alpha$, $1/2$ and $1$ playing the roles of $r_*$, $\beta$,
$\alpha_0$, $\varrho_*$ and $\epsilon_{\max}$, for each integer $3\le r\le L_{\rm cut}$
with $\delta_{C_r}\le\vartheta$, all for $1/4$ playing the role of $\chi$.

Let $n\ge n_0$, let $G$, $D$ and $F$ be as in the lemma, and let $U$ be a set of $D/2$
elements disjoint from $V(G)$. If at least $n/2$ vertices of $F$ lie in cycles longer
than $L_{\rm cut}$, we apply Proposition~\ref{prop:family:long-preparation} with the
parameters above. Otherwise, for some integer $3\le r\le L_{\rm cut}$, the $r$-cycles
of $F$ contain at least $n/(2L_{\rm cut})$ vertices. Then $\delta_{C_r}\le\vartheta$, as
$r$ is a component length of $F$, and we apply
Proposition~\ref{prop:family:ordinary-preparation} with the parameters above for
this $r$. In both cases, $G$ and the family $(F)_{w\in U}$ play the roles of $P$ and
$(F_w)_{w\in U}$, and $\varrho=2|U|/D=1$.

The proposition gives a set $I\subseteq V(G)$, and $S^0=G$ with probability one. As
$n\ge2$, the success probability is at least $1-1/4-n^{-10}>0$, so some outcome has a set
$A\subseteq E(S^0)=E(G)$ as in the proposition. The graph $S:=G$ is $2|U|$-regular, and
$\Delta(S\triangle S^0)=0$, $S[I]=S^0[I]$ and $A\subseteq E(S)$. Hence $G$ has an
edge-decomposition into $D/2$ copies of $F$, and each of them is a spanning subgraph
$F'\subseteq G$ with $F'\cong F$.
\end{proof}

\section{Regular edge partitions preserving prescribed subgraphs}
\label{sec:family:partition}

The preparation propositions (Propositions~\ref{prop:family:ordinary-preparation} and~\ref{prop:family:long-preparation})
require an exactly regular graph whose symmetric difference from its independent edge
sample has small maximum degree, whereas the class graphs $S_a^0$ of Lemma~\ref{lem:family:partition} need not be regular.
The proof of Theorem~\ref{thm:family:fixed-set} applies Lemma~\ref{lem:family:partition} to the
classes that remain after the small classes are removed.

The proof of Keevash and Staden~\cite[Lemma~9.1]{KeevashStaden2022}, which partitions a
typical digraph into regular parts, uses switchings that exchange two edges $xz$ and $yz$
at a middle vertex $z$ between two parts, with a cap on the use of each middle vertex.
We follow these switchings and their cap on the middle vertices. The many choices of
middle vertices come from the random class assignment, as in their proof, and from
$D\ge(1/2+\alpha)n$, where Keevash and Staden use typicality. Every switching exchanges edges between a class $a<k$
and the class $k$, whereas they choose the second part according to the degrees at $x$.
In place of their preliminary step, which makes the numbers of arcs of the parts exact, we
use switchings along three edges, which correct two degree errors of the same sign. Unlike
theirs, our partition keeps the sets $A_a$ and the edges inside the sets $I^{(b)}$ in
their classes, for every family $A_a\subseteq E(S_a^0)$ with $\sum_a|A_a|\le B_0$ chosen after sampling, and $P$ need not be
typical.

\begin{proof}[Proof of Lemma~\ref{lem:family:partition}]
We take $n$ large in terms of $\alpha$, $k$, $(\underline\varrho_a)_a$, $(\xi_a)_a$
and $B_0$. If $k=1$, then $\varrho_1=1$, so $S_1^0=P$, and $S_1:=P$
satisfies~\eqref{eq:family:partition-classes} for every $A_1$. Let $k\ge2$. Let
$Z:=\bigcup_bP[I^{(b)}]$, $P':=P-E(Z)$ and
$\beta:=(\alpha-\epsilon_\Sigma)\min_a\underline\varrho_a^2$. The sets $I^{(b)}$, and
hence $Z$ and $P'$, are fixed before sampling, and
$\Delta(Z)\le\sum_b|I^{(b)}|\le\epsilon_\Sigma n$. As
$|N_P(x)\cap N_P(y)|\ge2D-n\ge2\alpha n$, any two distinct vertices $x,y$ have at
least $2(\alpha-\epsilon_\Sigma)n$ common neighbors in $P'$.

Let $\mathcal G$ be the event that~\eqref{eq:family:partition-degrees}
and~\eqref{eq:family:partition-paths} below hold. We show that
\begin{equation}
 \Pr(\mathcal G^c)\le2kn\exp(-2n^{1/5})+2kn^2\exp(-\beta n/4)\le n^{-10}.
 \label{eq:family:partition-failure}
\end{equation}
The first condition is
\begin{equation}
 d_{S_a^0}(v)=2m_a\pm n^{3/5}\qquad(a\in[k],\ v\in V(P)).
 \label{eq:family:partition-degrees}
\end{equation}
Each $d_{S_a^0}(v)$ is a sum of $D$ independent indicators, and its mean is
$\varrho_aD=2m_a$. As $D<n$, McDiarmid's bounded-differences inequality
(Theorem~\ref{thm:prelim:bounded-differences}) and a union bound show
that~\eqref{eq:family:partition-degrees} fails with probability at most
$2kn\exp(-2n^{1/5})$. The second condition is that, for all $a\in[k-1]$,
$(i,j)\in\{(a,k),(k,a)\}$ and distinct $x,y\in V(P)$,
\begin{equation}
 |\{z:xz\in E(P')\cap E(S_i^0),\ zy\in E(P')\cap E(S_j^0)\}|\ge\beta n.
 \label{eq:family:partition-paths}
\end{equation}
For fixed $a,i,j,x,y$, distinct common neighbors $z$ of $x$ and $y$ in $P'$ give
disjoint pairs of edges $xz,zy$. So they satisfy the condition independently, each
with probability $\varrho_i\varrho_j\ge\min_a\underline\varrho_a^2$, and the
left-hand side has mean at least $2\beta n$. The lower tail of Chernoff's inequality
(Lemma~\ref{lem:prelim:chernoff}), with $1/2$ playing the role of $\varepsilon$, bounds the
failure probability by $\exp(-\beta n/4)$. A union bound over the at most $2kn^2$
choices of $a,i,j,x,y$ gives~\eqref{eq:family:partition-failure}, as $n$ is large. On
$\mathcal G$, by~\eqref{eq:family:partition-paths}, every vertex has at least $\beta n$
neighbors in $P'$ joined to it by edges of $S_i^0$, for each $i\in[k]$.

Fix an outcome in $\mathcal G$ and a family $A_a\subseteq E(S_a^0)$ $(a\in[k])$ with
$\sum_a|A_a|\le B_0$. We move edges between a class $a<k$ and the class $k$ by
\emph{switchings}. A switching along a path $xzy$ whose edges $xz,zy$ lie in the
classes $a,k$ moves $xz$ to $k$ and $zy$ to $a$. A switching along a path $xzz'y$, or
along a triangle $xzz'x$ if $x=y$, whose edges lie in the classes $a,k,a$ or $k,a,k$
interchanges the classes $a$ and $k$ on these edges. In both cases $z\notin\{x,y\}$, and in the second also
$z'\notin\{x,y,z\}$. A switching changes the degrees in the
classes $a$ and $k$ only at $x$ and $y$, and it changes no degree in the other classes.
We use only edges of $P'$ outside $\bigcup_bA_b$ whose class has not changed before.

We treat the classes $a=1,\ldots,k-1$ in turn. The switchings for a class $b$ change
only edges of the classes $b$ and $k$. So, when the treatment of class $a$ starts,
class $a$ consists of the edges of $S_a^0$, and $t_a(v):=d_{S_a^0}(v)-2m_a$ satisfies $|t_a(v)|\le n^{3/5}$
by~\eqref{eq:family:partition-degrees}. As $\sum_vt_a(v)=2e(S_a^0)-2nm_a$ is even, so
is $\sum_v|t_a(v)|$. We list each vertex $v$ exactly $|t_a(v)|$ times and split the
list into pairs. For a pair of entries $x,y$ with $t_a(x)>0>t_a(y)$, we switch along a
path $xzy$ with classes $a,k$. Here $x\ne y$, as all entries of one vertex have the same
sign. For a pair with $t_a(x),t_a(y)>0$, we switch along $xzz'y$ with classes $a,k,a$,
and if $t_a(x),t_a(y)<0$, with classes $k,a,k$. Each switching moves the degrees in
class $a$ of its ends towards $2m_a$, by one for each of its two entries. Afterwards
every vertex has degree $2m_a$ in class $a$, and the degrees in the classes
$b\notin\{a,k\}$ are unchanged.

A vertex that has been $z$ or $z'$ in $\lceil n^{4/5}\rceil$ switchings is not chosen
again in these roles. The lists have at most $kn^{8/5}$ entries in total, and each
switching treats two entries and has at most two such vertices, so at most $kn^{4/5}$
vertices are excluded in this way. Each entry of a vertex $v$ accounts for one edge at
$v$ that changes its class, and each switching with $v$ as $z$ or $z'$ for two. So at
most $kn^{3/5}+2\lceil n^{4/5}\rceil$ edges at $v$ change their class. For $xzy$ we
choose $z$ by~\eqref{eq:family:partition-paths} for $x,y$ and $(i,j)=(a,k)$. For
$xzz'y$ we first choose a neighbor $z'\notin\{x,y\}$ of $y$ in $P'$ with $z'y$ in
class $a$ or $k$, as required, and then $z\ne y$
by~\eqref{eq:family:partition-paths} for $x,z'$ and $(i,j)=(a,k)$ or $(k,a)$,
respectively. At each choice, the excluded vertices, the changed edges and the edges
of $\bigcup_bA_b$ at the given vertices, and the vertex $x$ or $y$ rule out at most
$kn^{4/5}+2(kn^{3/5}+2\lceil n^{4/5}\rceil)+2B_0+1<\beta n$ of the at least $\beta n$
candidates.

Let $S_a$ be the final graph of class $a$. Then $E(P)=\dot\bigcup_aE(S_a)$,
$d_{S_a}(v)=2m_a$ for $a<k$, and $d_{S_k}(v)=D-\sum_{a<k}2m_a=2m_k$, as
$\sum_am_a=D/2$. The edges of $S_a\triangle S_a^0$ have changed their class, so
$\Delta(S_a\triangle S_a^0)\le kn^{3/5}+2\lceil n^{4/5}\rceil\le\xi_an$. No edge of $Z$
or of $\bigcup_bA_b$ changes its class, so $S_a[I^{(b)}]=S_a^0[I^{(b)}]$ for all $a,b$,
and $A_a\subseteq E(S_a)$. This holds for every such family on every outcome in
$\mathcal G$, and $\Pr(\mathcal G)\ge1-n^{-10}$
by~\eqref{eq:family:partition-failure}.
\end{proof}

\clearpage
\section*{Acknowledgments}
We would like to thank Daniela K\"{u}hn, Deryk Osthus, Vincent Pfenninger and Jigang Choi for valuable discussions about this project.
We are also grateful to Allan Lo and Katherine Staden for their many helpful comments on the third author's PhD thesis, which forms part of this paper.

\section*{Statement on the use of AI}
The project began in 2022, when the authors started working on the degree
threshold for resolvable cycle decompositions
(Corollary~\ref{cor:resolvable_threshold}). Part of this joint work
of the three authors appeared in the third author's PhD
thesis~\cite{Oviedo2024Thesis}, which contains special cases of three
ingredients of the present paper: approximate wheel decompositions obtained by
lifting fractional cycle decompositions, cover-down lemmas, and the
construction of absorbers via transformers.

In 2026, the authors developed these ideas in two separate papers, one for
each of two kinds of $2$-factors: those with only long cycles, and those with
only cycles of a single bounded length.

The first, which we call the \emph{long-cycle paper}~\cite{KMO2026_long},
dates from early 2026 and resolves the long Oberwolfach problem in the more
general setting of robust outexpanders and robust expanders. It proves that,
for large $n$, every $n$-vertex regular robust outexpander $G$ of degree
linear in $n$ has an $F$-decomposition for every $n$-vertex digraph $F$ consisting of
vertex-disjoint directed cycles, all sufficiently long, where the required lower
bound on the cycle lengths depends only on the expansion parameters and the
density of $G$. This significantly extends the Hamilton decomposition theorem of K\"uhn and
Osthus~\cite{KuhnOsthus2013Hamilton}. The long-cycle paper also proves the
analogous result for graphs: for large $n$, every $n$-vertex regular robust
expander $G$ of even degree linear in $n$ has an $F$-decomposition for every
$n$-vertex $2$-regular graph $F$ whose cycles are all sufficiently long, with
the same dependence of the lower bound on the cycle lengths.

The second, which we call the \emph{bounded-cycle paper}, dates from the
summer of 2026 and proves $\delta^{\rm res}_{C_r}\le\delta_{C_r}$ for every
$r\ge3$, which is the upper bound in
Corollary~\ref{cor:resolvable_threshold}. Its proof adapts the iterative
absorption argument of the thesis and its construction of wheel absorbers via
transformers. It also constructs balanced fractional $C_r$-decompositions of
$C_r$-divisible graphs directly, by combining linear programming duality with
an exact $C_r$-decomposition theorem that bounds the total cost of the chosen
cycles. The authors found this construction before they were aware of the
work of Delcourt, Henderson, Lesgourgues and
Postle~\cite{DelcourtHendersonLesgourguesPostle2025}, which uses a different
method. For balanced fractional cycle decompositions, the present paper uses
their theorem as a black box (Theorem~\ref{thm:four:dense-spread}) instead of
giving a self-contained proof based on the authors' construction.

While this construction is not used here, several other ingredients of the
present paper come from the long-cycle and bounded-cycle papers. The
correction of the wheel weights appears in both, and the idea of absorbers for
cycle factors comes from the long-cycle paper, although both appear there in
slightly different forms. All of these
ingredients concern the ordinary (unmarked) cycle and wheel decompositions
that are also treated in the present paper. In addition, the path weightings
and endpoint matrices of Section~\ref{sec:writing:cyclic-fractional} come from
the long-cycle paper, and Theorem~\ref{thm:four:long-capacities}, which adapts
the rapid mixing argument of Joos and K\"uhn~\cite{JK2022} and uses Brouwer's
fixed-point theorem, extends a theorem of that paper. All proof ideas in the
long-cycle paper and the bounded-cycle paper are entirely due to the authors.
In writing these two papers, AI tools were used only to polish the
presentation of the authors' arguments, and not to provide ideas.

The authors also proved several new results on fractional decompositions in
cyclic-partite graphs. These results, together with their random
sparsification extensions, are needed to prove
Theorem~\ref{thm:new:prescribed-factor} in the special case of a single
prescribed $2$-factor $F$ (that is, for $F$-decompositions) by adapting the
high-level strategy of Glock, Joos, Kim, K\"uhn and
Osthus~\cite{GlockEtAl2021Oberwolfach}; there, they are used to construct the
absorbers. However, this approach also requires
the fractional version of the tripartite Nash-Williams conjecture and the
corresponding random sparsification results, which the authors were unable to
prove.

The authors therefore considered a different strategy for proving
Theorem~\ref{thm:new:prescribed-factor}, which allows prescribed $2$-factors
with arbitrary cycle lengths and thus combines the two kinds of $2$-factors
above. After studying the proof of Keevash and
Staden~\cite{KeevashStaden2022}, the authors realized that this strategy requires
neither the fractional tripartite Nash-Williams conjecture nor its random
sparsification results. Following Keevash and Staden, the strategy encodes
long cycles by marked wheels, so it needs marked variants of the ordinary
cycle and wheel decompositions from the long-cycle and bounded-cycle papers.
The main ingredients of these marked variants can be deduced from the results
of these two papers: from the long-cycle paper for long cycles, and from the
bounded-cycle paper for cycles of one bounded length. The authors knew that
Theorem~\ref{thm:new:prescribed-factor} would follow if the strategy could be
extended to these marked variants. However, the drafts of the long-cycle and
bounded-cycle papers together run to about 150 pages, and, while the strategy
is clear, many tedious estimates and computations are needed to adapt both
papers to the marked setting and to combine them.

To assist with this, the authors supplied their drafts of the long-cycle paper
and the bounded-cycle paper, together with the strategy, to ChatGPT 5.6 Sol
and ChatGPT 6 Astra. For the present paper, the models adapted each ingredient to the marked setting, combined the ingredients according to
the strategy provided, carried out the computations, and wrote technical parts
of the proofs. With this help, the authors completed a draft of the
present paper much sooner than they had expected. The authors also used
ChatGPT 6 Astra and Claude Opus 5.5 to polish the writing and to proofread the
paper. The authors take full responsibility for the entire content and
integrity of this paper.

\section*{Lean formalization}
Theorem~\ref{thm:new:prescribed-factor} has been formalized
and proved in Lean~4. The source code and a brief description
of the formalization are available at
\url{https://github.com/methuku-git-hub/generalized-oberwolfach-lean}.
There, the formal statement is \texttt{Oberwolfach.MainTheorem}, and its
proof is \texttt{Oberwolfach.mainTheoremProof}.
A verified version of the formalization, at commit
\href{https://github.com/methuku-git-hub/generalized-oberwolfach-lean/tree/c0d30d23c6c58dc41c03c9ce126e1ce1d846519a}%
{\texttt{c0d30d2}}, is registered in the Palomar registry as
\href{https://palomar-registry.org/entry?id=PALOMAR-2026-11-18-000003&version=1}%
{\texttt{PALOMAR-2026-11-18-000003} (version~1)}.

\appendix
\section{Concentration and sampling estimates}

\subsection{Proof of Lemma~\ref{lem:pr:wi-interactions}}
\label{app:proof:lem-pr-wi-interactions}
\begin{proof}
Recall that $E_1,E_2$ partition the indices with positive total weight $b(f)=\sum_{T\ni f}w_T$, with $b(f)\le C/a$ on $E_1$ and $b(f)\le C/a^2$ on $E_2$.
Let $J_1\subseteq J$ consist of the coordinates on which at least
one indicator $I_f$ with $f\in E_1$ depends. Let $J_2\subseteq J\setminus J_1$
consist of the remaining coordinates on which at least one indicator
$I_f$ with $f\in E_2$ depends. Then
$|J_1|\le CBa$ and $|J_2|\le CBa^2$. Set
\begin{equation*}
 c_j:=\begin{cases}
 CB/a,&j\in J_1,\\
 CB/a^2,&j\in J_2,\\
 0,&j\notin J_1\cup J_2.
 \end{cases}
\end{equation*}
For outcomes $\mathbf z,\mathbf z'$ differing only at coordinate $j$,
each product $\prod_{f\in T}I_f$ changes only if at least one of its
indicators changes, and its absolute change is at most one.
Since $w_T\ge0$, summing over $T\in\mathcal T$ gives
\begin{equation*}
 |Z(\mathbf z')-Z(\mathbf z)|
 \le\sum_{f:I_f(\mathbf z')\ne I_f(\mathbf z)}b(f).
\end{equation*}
At most $B$ indicators with $b(f)>0$ change. If $j\in J_1$, each
has $b(f)\le C/a$, since $a\ge1$. If $j\in J_2$, all such indicators
belong to $E_2$, so each has $b(f)\le C/a^2$. If $j\notin J_1\cup J_2$, no indicator with $b(f)>0$ changes.
Thus $|Z(\mathbf z')-Z(\mathbf z)|\le c_j$ in every case, and $\sum_{j\in J}c_j^2 \le CBa(CB/a)^2+CBa^2(CB/a^2)^2 \le 2C^3B^3/a$.
\end{proof}

\subsection{Proof of Theorem~\ref{thm:new:fresh-candidacy}}
\label{app:proof:thm-new-fresh-candidacy}
\begin{proof}
Set $\eta_0:=\min\{1,\epsilon\}p_*^2/200$ and $\zeta:=\eta_0/40$. Given $b$
and $\rho$, let $N_0$ be such that every $N\ge N_0$ satisfies
$2(b+1)/(\epsilon^2\rho aN)<p_*^2/8$ and
$4{(N+1)^2}\exp(-2\eta_0^2\rho^2aN)\le N^{-10}$.

Let $\mathcal E$ be the event that
\begin{equation}
\begin{gathered}
 d_D(x;B')=(p\pm2\eta_0)\rho n\quad(x\in A),\qquad
 d_D(y;A')=(p\pm2\eta_0)\rho m\quad(y\in B),\\
 |N_D(x)\cap N_D(x')\cap B'|\le(p^2+2\eta_0)\rho n
                    \quad(x\in A,\ x'\in A\setminus(N_J(x)\cup\{x\})),\\
 |A'|=(1\pm\eta_0)\rho m,\qquad |B'|=(1\pm\eta_0)\rho n.
\end{gathered}
\label{eq:new:fresh-endpoint-candidacy:E5}
\end{equation}
These estimates concern every vertex of $A\cup B$, sampled or not.
Each count $X$ in \eqref{eq:new:fresh-endpoint-candidacy:E5} is a function of
the independent indicators of the events $v\in A'\cup B'$ for $v\in A\cup B$.
It depends only on the indicators of the vertices of $B$, or only on those of
$A$, and changes by at most one when one indicator changes.
By the degree assumptions and the definition of $J$, the expectations of the
five counts are $(p\pm\eta_0)\rho n$, $(p\pm\eta_0)\rho m$, at most
$(p^2+\eta_0)\rho n$, $\rho m$ and $\rho n$, respectively.
If $X$ depends only on the indicators of the vertices of $B$,
McDiarmid's inequality (Theorem~\ref{thm:prelim:bounded-differences}), with these $n$ indicators, with
$1$ playing the role of every $b_i$ and $\eta_0\rho n$ playing the role of $t$, gives
\begin{equation*}
 \Pr\bigl(|X-\mathbb EX|\ge\eta_0\rho n\bigr)
 \le2\exp(-2\eta_0^2\rho^2n)\le2\exp(-2\eta_0^2\rho^2aN),
\end{equation*}
and the same holds with $A$ and $m$ in place of $B$ and $n$.
Unless one of these deviations occurs, $\mathcal E$ holds.
There are at most $m+n+m^2+2\le2(N+1)^2$ counts, so
\begin{equation}
 \Pr(\mathcal E^c)\le4(N+1)^2\exp(-2\eta_0^2\rho^2aN)\le N^{-10}.
 \label{eq:prob:cor:new:bernoulli-candidacy}
\end{equation}

Suppose that $\mathcal E$ holds. Let $A''\subseteq A$, $B''\subseteq B$ and
$F\subseteq D[A'',B'']$ satisfy
$|A''\triangle A'|+|B''\triangle B'|\le\zeta s_R$ and $\Delta(F)\le\zeta s_R$,
and set $D'':=D[A'',B'']-F$. As $s_R\le\min\{\rho m,\rho n\}$ and
$\eta_0\le1/200$,
\begin{equation*}
 |A''|=(1\pm(\eta_0+\zeta))\rho m\ge3\rho m/4,\qquad
 |B''|=(1\pm(\eta_0+\zeta))\rho n\ge3\rho n/4.
\end{equation*}
For $x\in A''$, the degree $d_{D''}(x)$ differs from $d_D(x;B')$ by at most
$|B''\triangle B'|+\Delta(F)\le2\zeta\rho n$. As $p\le1$, it follows that
$|d_{D''}(x)-p|B''||\le(3\eta_0+3\zeta)\rho n\le5\eta_0|B''|$. In the same
way, $|d_{D''}(y)-p|A''||\le5\eta_0|A''|$ for $y\in B''$.
For $x\in A''$ and $x'\in A''\setminus(N_J(x)\cup\{x\})$,
\begin{equation*}
 |N_{D''}(x)\cap N_{D''}(x')|
 \le|N_D(x)\cap N_D(x')\cap B'|+|B''\setminus B'|
 \le(p^2+2\eta_0+\zeta)\rho n\le(p^2+5\eta_0)|B''|.
\end{equation*}
So the graph $J[A'']$, of maximum degree at most $b$, contains every distinct
pair $x,x'\in A''$ with more than $(p^2+5\eta_0)|B''|$ common neighbors in
$D''$.

Since $p-5\eta_0\ge p_*/2$, the degree estimates give \textup{(i)}.
For $P\subseteq A''$ and $Q\subseteq B''$ with
$|P|\ge\epsilon|A''|$ and $|Q|\ge\epsilon|B''|$,
Lemma~\ref{lem:new:cuts-from-codegrees}, with $A''$, $B''$, $D''$, $J[A'']$
and $5\eta_0$ playing the roles of $A$, $B$, $D$, $J$ and $\eta$, gives
\begin{equation*}
 \left|\frac{e_{D''}(P,Q)}{|P||Q|}-p\right|^2
 \le\frac{15\eta_0}{\epsilon}
       +\frac{b+1}{\epsilon^2|A''|}<\frac{p_*^2}{4},
\end{equation*}
as $15\eta_0/\epsilon<p_*^2/8$, $|A''|\ge\rho aN/2$ and $N\ge N_0$.
Thus $e_{D''}(P,Q)\ge(p-p_*/2)|P||Q|\ge(p_*/2)|P||Q|$, which gives
\textup{(ii)}. These bounds hold on $\mathcal E$ simultaneously for all such
$A''$, $B''$ and $F$, so \eqref{eq:prob:cor:new:bernoulli-candidacy} proves
the theorem.
\end{proof}

\section{Matching, cuts and auxiliary constructions}

\subsection{Proof of Lemma~\ref{lem:new:weighted-resource-matching}}
\label{app:proof:lem-new-weighted-resource-matching}

To estimate the sums of nonnegative functions over a matching simultaneously,
we use the following simple-hypergraph theorem of Ehard, Glock
and Joos~\cite[Theorem~1.2]{EGJ2020}.

\begin{theorem}[Ehard--Glock--Joos]
\label{thm:prelim:weighted-matching}
Let $k\ge2$ be an integer, let $0<d<1$, and let $a:=d/(50k^2)$.
There is $\Delta_0=\Delta_0(k,d)$ such that the following holds for every $\Delta\ge\Delta_0$.
Let $\mathcal H$ be a simple $k$-uniform hypergraph with
$\Delta(\mathcal H)\le\Delta$, $\Delta_2(\mathcal H)\le\Delta^{1-d}$,
and $|E(\mathcal H)|\le\exp(\Delta^{a^2})$, where $\Delta_2(\mathcal H)$
is the maximum codegree of a pair of distinct vertices.
Let $\mathcal F$ be a family of at most $\exp(\Delta^{a^2})$ functions
$f:E(\mathcal H)\to\mathbb R_{\ge0}$. For $S\subseteq E(\mathcal H)$,
write $f(S):=\sum_{e\in S}f(e)$. Suppose that
$f(E(\mathcal H))\ge\|f\|_\infty\Delta^{1+d}$ for every $f\in\mathcal F$.
Then there is a matching $M\subseteq E(\mathcal H)$ such that
\begin{equation*}
 f(M)=(1\pm\Delta^{-a})f(E(\mathcal H))/\Delta\qquad(f\in\mathcal F).
\end{equation*}
\end{theorem}

\begin{proof}[Proof of Lemma~\ref{lem:new:weighted-resource-matching}]
It suffices to consider $0<\gamma<1$. Set $\eta_0:=\gamma/40$, and suppose
$V:=V(\mathcal H)\ne\varnothing$. The empty case is immediate.
Write $\iota:=\iota_{\mathcal H}$.
Here $\iota(h)$ is the set of vertices incident with the edge index
$h$.
Set $T:=\sqrt n$. Each $h\in E(\mathcal H)$ has distinct vertices $u,v\in\iota(h)$, so
$w(h)\le d_w(u,v)\le C_{\rm cg}/n$, and hence $Tw(h)\le1$ for large $n$. Let
$\mathcal H'$ be the random hypergraph on $V$ whose edge set $E'\subseteq E(\mathcal H)$
contains each $h$ independently with probability $Tw(h)$, with incidence map
$\iota|_{E'}$. We show that, with positive probability, for all $v\in V$, all distinct
$u,v\in V$ and all $g\in\mathcal F$,
\begin{equation*}
 d_{\mathcal H'}(v)=(1\pm2\eta_0)T,\qquad
 d_{\mathcal H'}(u,v)\le\sqrt T,\qquad
 g(E')=(1\pm\eta_0)TW_g.
\end{equation*}
As $E(\mathcal H)$ is finite, each of these quantities is a sum of finitely many
independent random variables in $[0,1]$, one for each $h\in E(\mathcal H)$.
The mean of $d_{\mathcal H'}(v)$ is $\mu_v:=Td_w(v)=(1\pm\eta_0)T$. The two-sided bound of
Chernoff's inequality (Lemma~\ref{lem:prelim:chernoff}), with $\eta_0T/\mu_v\le\eta_0/(1-\eta_0)\le1$ playing the role
of $\varepsilon$, bounds the failure probability by $2\exp(-\eta_0^2T/(3+3\eta_0))$.
The mean of $d_{\mathcal H'}(u,v)$ is $Td_w(u,v)\le C_{\rm cg}/\sqrt n$. If it is zero,
then $d_{\mathcal H'}(u,v)=0$. Otherwise it is at most $\sqrt T=n^{1/4}$ for large $n$,
and the upper tail of Lemma~\ref{lem:prelim:chernoff}, with $\sqrt T$ playing the role of $t$,
bounds the failure probability by $(eC_{\rm cg}n^{-3/4})^{n^{1/4}}$.
The mean of $g(E')$ is $TW_g\ge an^{3/2}$. The two-sided bound of
Lemma~\ref{lem:prelim:chernoff}, with $\eta_0$ playing the role of $\varepsilon$, bounds the
failure probability by $2\exp(-\eta_0^2an^{3/2}/3)$.
As $|V|,|\mathcal F|\le n^B$, the sum of these bounds over all $v$, all pairs $u,v$ and
all $g$ is less than $1$ for large $n$. We fix such an outcome. As $|\iota(h)|\ge2$ for
every $h$, summing the degrees gives $|E'|\le(1+2\eta_0)T|V|/2\le n^{B+1}$.

Let $k:=r+1$. Enlarging each $h\in E'$ by $k-|\iota(h)|\ge1$ new vertices, with
disjoint new vertex sets for distinct $h$, gives a simple
$k$-uniform hypergraph $\widehat{\mathcal H}$ with one edge $\widehat h$ for each
$h\in E'$. With $\Delta:=\lceil(1+2\eta_0)T\rceil$, $\widehat{\mathcal H}$
has maximum degree at most $\Delta$ and maximum codegree at most
$\max\{\sqrt T,1\}\le\Delta^{1/2}$, as each new vertex lies in one edge.
On $E(\widehat{\mathcal H})$, we use the functions
$\widehat h\mapsto|\iota(h)\cap S|$ for $S\in\mathcal S$,
and $\widehat h\mapsto g(h)$ for $g\in\mathcal F$.
These functions have maximum at most $r$. Their totals $\sum_{v\in S}d_{\mathcal H'}(v)$
and $g(E')$ are at least $(1-2\eta_0)aTn$, as $|S|\ge an$ and $W_g\ge an$. Their number
is at most $2n^B$, and $e(\widehat{\mathcal H})=|E'|\le n^{B+1}$.
Since $\Delta^{3/2}=O(n^{3/4})$ and $Tn=n^{3/2}$, each function has total at least
its maximum times $\Delta^{3/2}$ for sufficiently large $n$.
The number of functions and the number of hyperedges are polynomial in
$n$, whereas $\exp(\Delta^{(1/(100k^2))^2})$ eventually exceeds
both bounds.
Thus the function-weight and size hypotheses of
Theorem~\ref{thm:prelim:weighted-matching} hold.

We apply the Ehard--Glock--Joos theorem
(Theorem~\ref{thm:prelim:weighted-matching}) with $\widehat{\mathcal H}$, $k$, $1/2$,
$\Delta$ and these functions playing the roles of $\mathcal H$, $k$, $d$, $\Delta$ and
$\mathcal F$. For sufficiently large $n$, we have $\Delta\ge T\ge\Delta_0(k,1/2)$ and
$\Delta\le(1+3\eta_0)T$, and its error $\nu:=\Delta^{-1/(100k^2)}$ satisfies
$\nu\le\eta_0$.
Replacing each selected edge $\widehat h$ by $h$ gives
a matching $M\subseteq E'$ in $\mathcal H$, since distinct selected edges have
disjoint original incidence sets. Consequently
\begin{equation*}
 |S\cap V(M)|\ge
 \frac{(1-\nu)(1-2\eta_0)}{1+3\eta_0}|S|
 \ge(1-\gamma)|S|,
\end{equation*}
and
\begin{equation*}
 \frac{(1-\nu)(1-\eta_0)}{1+3\eta_0}W_g
 \le g(M)\le\frac{(1+\nu)(1+\eta_0)}{1+2\eta_0}W_g.
\end{equation*}
The choice of $\eta_0$ gives the required bounds for $g(M)$.
\end{proof}

\subsection{Proof of Lemma~\ref{lem:four:random-regularization}}
\label{app:proof:lem-four-random-regularization}
\begin{proof}
Set $\delta_0:=\min\{\beta/4,1/8\}$, $h:=2\delta_0$, $C:=4/h$ and
$\eta_0:=\delta_0^2/36$. Let $0<\eta<\eta_0$, and write $s_0:=\sqrt\eta$ and
$p:=Cs_0$. Let $f(v):=d_B(v)-k$ for $v\in A_1\cup A_2$. It suffices to
find $z:E(B)\to[0,p]$ with incident sum $f(v)$ at every vertex $v$ and to set
$w:=1-z$.

As $s_0<\delta_0/6\le1/48$, the degree assumptions give
$k\ge(1/2+\beta-\eta-s_0)m>0$ and $0<(s_0-\eta)m\le f(v)\le(s_0+\eta)m$ for
every $v$. Let $M:=\sum_{v\in A_1}f(v)=\sum_{v\in A_2}f(v)$. Then $M/m$ satisfies
the same bounds. Since $\eta=s_0^2$,
\begingroup\displaywidowpenalty=10000
\begin{equation*}
 \frac{s_0+\eta}{s_0-\eta}=\frac{1+s_0}{1-s_0}\le1+\delta_0,
 \qquad \frac{s_0+\eta}{p}=\frac{1+s_0}{C}\le\frac h2.
\end{equation*}\endgroup
Hence $M/p\le hm^2/2$ and $\frac{f(v)}p\in(1\pm\delta_0)\frac{M}{pm}$ for all
$v\in A_1\cup A_2$.

Let $S\subseteq A_1$ and $T\subseteq A_2$, and write
$s:=|S|/m$ and $t:=|T|/m$. Suppose $s+t>1-2\delta_0$.
If $s\le t$, then $t>1/2-\delta_0$ and $e_B(S,T)\ge |S|\bigl((1/2+\beta)m-(m-|T|)\bigr) \ge hm|S|$, since $\beta-\delta_0\ge h$.
The case $t\le s$ is symmetric. Thus
Lemma~\ref{lem:prelim:normalized-demands}, with $h$ as here and
with $A_1$, $A_2$, $m$, $m$, $\delta_0$, $M/p$ and $f/p$ playing the roles of
$X$, $Y$, $a$, $b$, $\delta$, $M$ and $f$, gives
$q:E(B)\to[0,1]$ with incident sum $f(v)/p$ at every vertex $v$.
Then $z:=pq$ takes values in $[0,p]$ and has incident sum $f(v)$ at every
vertex $v$. So $w=1-z$ takes values in $[1-p,1]=[1-C\sqrt\eta,1]$, and its
incident sum at every vertex $v$ is $d_B(v)-f(v)=k$.
\end{proof}

\subsection{Proof of Lemma~\ref{lem:new:cuts-from-codegrees}}
\label{app:proof:lem-new-cuts-from-codegrees}
\begin{proof}
Among the ordered pairs $(x,x')\in P\times P$, at most
$(b+1)|P|$ satisfy $x=x'$ or $xx'\in E(J)$. For these pairs
we use $|N_D(x)\cap N_D(x')|\le n$, and for all other pairs
we use the bound $(p^2+\eta)n$. Since $e_D(P,B)\ge(p-\eta)|P|n$ and $p\le1$,
\begin{equation*}
 \sum_{y\in B}(d_D(y;P)-p|P|)^2 =\sum_{x,x'\in P}|N_D(x)\cap N_D(x')| -2p|P|e_D(P,B)+p^2|P|^2n\le3\eta|P|^2n+(b+1)|P|n.
\end{equation*}
We apply Cauchy--Schwarz to
$e_D(P,Q)-p|P||Q|=\sum_{y\in Q}(d_D(y;P)-p|P|)$.
\end{proof}

\subsection{Proof of Lemma~\ref{lem:pr:ordinary-endpoints}}
\label{app:proof:lem-pr-ordinary-endpoints}
\begin{proof}
We partition $S$ uniformly into two sets $S_1,S_2$ of size $m$.
The hypergeometric Chernoff bound (Lemma~\ref{lem:prelim:chernoff})
combined with a union bound over $T$ shows that,
for sufficiently large $m$, there is a partition with
$d_D(u;S_i)\ge\lambda m/2$ for every $u\in T$ and $i\in\{1,2\}$.
We apply Lemma~\ref{lem:pairing:degree-cut-hall} to $D[S_1,T]$,
with $m$, $\lambda/2$ and $\varepsilon$ playing the roles of $s$, $\lambda$
and $\epsilon$, to obtain a perfect matching. Write $v_u\in S_1$ for the vertex matched to $u$.

Form $D'$ from $D[S_2,T]$ by deleting, for each $u\in T$, the edges from $u$
to $N_{B_0}(v_u)\cap S_2$. At most $b_0$ edges are deleted at $u$. For each $w\in S_2$, at most
$b_0$ vertices $v_u$ are adjacent to $w$ in $B_0$. Since distinct vertices $u$ have distinct
partners in the
perfect matching, at most $b_0$ edges are deleted at any vertex of $S_2$. It follows that
$\delta(D')\ge\lambda m/4$ for sufficiently large $m$.
For $X\subseteq S_2$, $Y\subseteq T$ with $|X|,|Y|\ge\varepsilon m$,
\begin{equation*}
 e_{D'}(X,Y)\ge\lambda|X||Y|-b_0\min\{|X|,|Y|\}>0,
\end{equation*}
since $\lambda\varepsilon m>b_0$.
Lemma~\ref{lem:pairing:degree-cut-hall}, applied to $D'$ with $m$,
$\lambda/4$ and $\varepsilon$ playing the roles of $s$, $\lambda$ and
$\epsilon$, gives a perfect matching. If $w_u\in S_2$ is matched to $u$, then
$uv_u,uw_u\in E(D)$ and $v_uw_u\notin E(B_0)$, as required.
\end{proof}

\subsection{Proof of Lemma~\ref{lem:new:marked-indegree-correction}}
\label{app:proof:lem-new-marked-indegree-correction}
\begin{proof}
Set $t_v:=|d_{M_0}^-(v)-f(v)|$, and let $E_v:=\varnothing$ when
$t_v=0$. For $t_v>0$, let $E_v$ consist of the incoming arcs in
$A\cap M_0$ if $d_{M_0}^-(v)>f(v)$, and in $A\setminus M_0$ otherwise.
Then $|E_v|\ge\rho n\ge t_v$ whenever $t_v>0$.
All arcs of $E_v$ enter $v$, so the sets $E_v$ are pairwise disjoint, and the
arcs of $E_v$ have distinct tails, as $P$ is oriented. We choose sets
$T_v\subseteq E_v$ with $|T_v|=t_v$ such that at most $2\eta n/\rho+1$ arcs of
$T:=\bigcup_vT_v$ leave each vertex. If $2\eta\ge\rho$, any choice works, as at
most $n-1\le2\eta n/\rho$ arcs of $P$ leave each vertex. If $2\eta<\rho$, we
choose the sets $T_v$ one at a time, using only arcs $u\to v$ such that at most
$2\eta n/\rho$ of the arcs chosen so far leave $u$. As at most
$\sum_vt_v\le\eta n^2$ arcs are chosen in total, fewer than $\rho n/2$ tails
are excluded at any stage. As the arcs of $E_v$ have distinct tails, more than
$|E_v|-\rho n/2\ge\rho n/2>\eta n\ge t_v$ of them remain if $t_v>0$, and $T_v$
adds at most one arc at each tail. Hence at most $2\eta n/\rho+1$ arcs of $T$
leave each vertex. Let $M:=M_0\triangle T$. The arcs of $T$ entering $v$ are the
$t_v$ arcs of $T_v$, which are removed from $M_0$ if $d_{M_0}^-(v)>f(v)$ and
added otherwise, by the choice of $E_v$. Thus $d_M^-(v)=f(v)$ for every $v$, and
$M\triangle M_0=T\subseteq A$. Each vertex is the head of at most $\eta n$ arcs
of $T$ and the tail of at most $2\eta n/\rho+1$, so
$\Delta(J)\le\eta n+2\eta n/\rho+1=(1+2/\rho)\eta n+1$, proving
\eqref{eq:new:orientation-and-types:O2}.
\end{proof}

\section{Proof of Theorem~\ref{thm:four:cycle-fractional-threshold}}
\label{app:proof:thm-four-cycle-fractional-threshold}
\begin{proof}
By Proposition~\ref{prop:four:lower}, $\delta_{C_r}\ge1/2$.
Set $q:=\delta_{C_r}$.
If $q=1$, the assertion is immediate, so suppose that $q<1$.
Fix $\varepsilon>0$. It is enough to consider $\varepsilon<1-q$. Set
$R:=2r\lceil2/\varepsilon\rceil+1$, $\xi:=\varepsilon/(8R)$,
$\rho:=\varepsilon/R^2$ and $L:=\lceil2R^3/\varepsilon\rceil$. Then $R$ is odd,
$R\equiv1\pmod r$, $(q+\varepsilon)/R<\varepsilon/4$, $\xi<\varepsilon/4$ and
$(R-1)/(2L)<\rho/4$. Let $G$ be an $n$-vertex graph with
$\delta(G)\ge(q+\varepsilon)n$, where $n$ is sufficiently large in terms of $r$
and $\varepsilon$.
We shall partition $E(G)$ into edge sets $J_i$ of small maximum degree so that each $G-J_i$
is $C_r$-divisible and admits a $C_r$-decomposition. Averaging these
decompositions will give a fractional $C_r$-decomposition of $G$.
\startlocalclaims
\begin{localclaim}\label{clm:threshold:divisible-partition}
There is a partition $E(G)=J_1\mathbin{\dot\cup}\cdots\mathbin{\dot\cup}J_R$ such that, for every $i\in[R]$ and $v\in V(G)$,
\begin{align}
 d_{J_i}(v)&\equiv d_G(v)\pmod2, \label{eq:four:2reg-parity}\\
 |J_i|&\equiv e(G)\pmod r, \label{eq:four:2reg-size}\\
 d_{J_i}(v)&\le \frac{d_G(v)}R+\xi n. \label{eq:four:2reg-degree}
\end{align}
\end{localclaim}
\begin{proof}
Let each edge of $G$ receive a color from $[R]$ independently
and uniformly, and let $J_i^0$ be the set of edges of color $i$.
Chernoff's bound (Lemma~\ref{lem:prelim:chernoff}) gives,
with probability tending to one,
$d_{J_i^0}(v)=d_G(v)/R\pm\xi n/4$
for all $v \in V(G)$ and $i \in [R]$.
For distinct $u,v$ and $i<R$, let $W_i^0(u,v)$ be the set of
vertices $w\in N_G(u)\cap N_G(v)$ for which the two edges $uw,vw$
have colors $i$ and $R$ in some order. Since $|N_G(u)\cap N_G(v)| \ge d_G(u)+d_G(v)-n \ge 2\varepsilon n$,
we have $\mathbb E|W_i^0(u,v)|\ge 4\varepsilon n / R^2$.
Another application of Chernoff's bound (Lemma~\ref{lem:prelim:chernoff}) and a union bound over the $O_R(n^2)$
choices give
$|W_i^0(u,v)| \geq 2 \varepsilon n / R^2$ for all $u \ne v$ and $i < R$ simultaneously. Fix such a coloring.

Let $M:=e(G)$. For every $i<R$, choose
$a_i\in\{0,\ldots,r-1\}$ such that $|J_i^0|+a_i\equiv M\pmod r$.
The degree estimate above implies that $J_R^0$ has
$\Omega(n^2)$ edges, so we may recolor
$\sum_{i<R}a_i=O_{r,R}(1)$ distinct edges of color $R$, assigning color $i$ to exactly $a_i$ edges for each $i<R$.
Write $J_i$ for the color classes after recoloring. The choice of $a_i$
gives $|J_i|\equiv M\pmod r$ for $i<R$. Since the classes partition
$E(G)$ and $R\equiv1\pmod r$, the same congruence holds for $i=R$.
Only $O_{r,R}(1)$ edges changed color, so each degree $d_{J_i}(v)$
differs from $d_{J_i^0}(v)$ by at most $O_{r,R}(1)$.
For every $u\ne v$ and $i<R$, all but $O_{r,R}(1)$ vertices
$w\in W_i^0(u,v)$ still have one of $uw,vw$ in $J_i$ and the other
in $J_R$. Thus for sufficiently large $n$ there are at least $\rho n$
such vertices.

It remains to correct the degree parities without changing
the number of edges of any color.
For each $i<R$, let
$T_i:=\{v:d_{J_i}(v)\not\equiv d_G(v)\pmod2\}$.
Each $T_i$ has even cardinality, so it has a partition into pairs.
There are at most $(R-1)n/2$ resulting indexed pairs $(\{u,v\},i)$.
We process these pairs successively.
For $(\{u,v\},i)$, at least $\rho n$ vertices $w$ have one of $uw,vw$ in
$J_i$ and the other in $J_R$ after recoloring. We choose such a $w$ for the path
$uwv$, requiring both edges to be unused by earlier paths and $w$ to have been
used as a middle vertex fewer than $L$ times. At most
$(R-1)n/(2L)<\rho n/4$ vertices have already been used as a middle
vertex $L$ times.
Moreover, each vertex is an endpoint of at most one indexed pair
per color $i<R$ and is used as a middle vertex at most $L$ times.
Thus at most $R-1+2L$ previously used edges are incident with
each of $u,v$, excluding at most $2(R-1+2L)$ further candidates.
Hence the number of admissible choices is at least $\rho n-\frac{\rho n}{4}-2(R-1+2L)>0$ for sufficiently large $n$.

Interchanging the colors $i,R$ on each chosen path $uwv$
is well defined because these paths are edge-disjoint.
Each switch reverses the parity of $d_{J_i}(u)$ and $d_{J_i}(v)$,
leaves $d_{J_i}(w)$ unchanged, and preserves the number of edges of each color.
After all switches, $d_{J_i}(v)\equiv d_G(v)\pmod2$ for all $v \in V(G)$ and $i < R$.
Since $R$ is odd and the color classes partition $E(G)$, the same
congruence follows for color $R$.  For $i<R$, the switching stage
changes the color-$i$ degree of any vertex by at most $1$, and its
color-$R$ degree by at most $R-1$. As $n$ is sufficiently large, the claimed
degree bound \eqref{eq:four:2reg-degree} therefore holds.
\end{proof}

We now use the partition given by Claim~\ref{clm:threshold:divisible-partition}. For $i\in[R]$, let $H_i:=G-J_i$. Since every vertex of $C_r$ has degree two,~\eqref{eq:four:2reg-parity} and~\eqref{eq:four:2reg-size} show that each $H_i$ is $C_r$-divisible. Moreover, by~\eqref{eq:four:2reg-degree},
\begin{align*}
    d_{H_i}(v) \ge (1-1/R)d_G(v)-\xi n \ge \left(q+\varepsilon-\frac{q+\varepsilon}{R}-\xi\right)n > (q+\varepsilon/2)n \ge (\delta_{C_r}+\varepsilon/2)n.
\end{align*}
Thus, for sufficiently large $n$, the definition of $\delta_{C_r}$
gives a $C_r$-decomposition $\mathcal D_i$ of every $H_i$.
Every edge of $G$ belongs to exactly $R-1$ of the graphs
$H_1,\ldots,H_R$. For each copy $C'$ of $C_r$ in $G$, define
$\omega(C'):=\frac1{R-1} \bigl|\{i\in[R]:C'\in\mathcal D_i\}\bigr|$. For every edge
$e\in E(G)$, $\sum_{C'\ni e}\omega(C') =\frac1{R-1}\bigl|\{i:e\in E(H_i)\}\bigr|=1$. Hence $\omega$ is a
fractional $C_r$-decomposition of $G$.
Since $\varepsilon>0$ was arbitrary, $\delta_{C_r}^*\le\delta_{C_r}$, as required.
\end{proof}

\clearpage
\section*{Glossary of definitions and notation}

Page numbers indicate where the terms and notation are defined.

\begingroup
\small
\setstretch{1.04}
\renewcommand{\arraystretch}{1.12}
\setlength{\LTpre}{.5\baselineskip}
\setlength{\LTpost}{.5\baselineskip}
\begin{longtable}{@{}>{\raggedright\arraybackslash}p{.50\textwidth}>{\raggedright\arraybackslash}p{.38\textwidth}r@{}}
\toprule
\textbf{Term} & \textbf{Notation or description} & \textbf{Page}\\
\midrule
\endfirsthead
\multicolumn{3}{@{}l}{\emph{Glossary of definitions and notation (continued)}}\\[.4ex]
\toprule
\textbf{Term} & \textbf{Notation or description} & \textbf{Page}\\
\midrule
\endhead
\bottomrule
\endfoot
\textbf{Absorber templates with prescribed class sizes} & $T=(\kappa_T,\mathcal M_0^T,\mathcal M_1^T)$ & \pageref{gls:cycle-factor-absorber-templates}\\*
\hspace*{1em}All templates with edge types, if any, in $\{0,K\}$ & $\mathcal T^{\rm all}_{\mathbf a}$ & \pageref{gls:all-absorber-templates}\\
\addlinespace[.35ex]
\textbf{Additive error notation} & $a\pm b$ & \pageref{gls:interval-error-notation}\\
\addlinespace[.35ex]
\textbf{Auxiliary and physical incidence degrees} & $d_{\rm aux},d_{\rm phys},\Delta_*$ & \pageref{gls:auxiliary-and-physical-incidence-degrees}\\*
\hspace*{1em}Symmetric difference of extended graphs & $\mathcal Q\triangle\widetilde{\mathcal Q}$ & \pageref{gls:auxiliary-and-physical-incidence-degrees:difference}\\
\addlinespace[.35ex]
\textbf{Auxiliary endpoints and auxiliary arcs} & $x,y$ for $(x\to y,j)$; $x,u$ for $(xu,j)$ & \pageref{gls:auxiliary-endpoints-and-arcs}\\
\addlinespace[.35ex]
\textbf{Bipartite representation of a digraph} & $D_R,\beta_R$ & \pageref{gls:bipartite-representation-of-a-digraph}\\
\addlinespace[.35ex]
\textbf{Candidate wheel indices and physical edge sets} & $i,E_V(i),E_U(i),\iota(i)$ & \pageref{gls:candidate-wheel-indices-and-physical-incidence-sets}\\*
\hspace*{1em}Physical edge sets of a family of candidate wheels & $E_V(\mathcal P),E_U(\mathcal P)$ & \pageref{gls:physical-edge-sets-of-candidate-wheel-families}\\
\addlinespace[.35ex]
\textbf{Common marked cycle estimates} & for one hub pair & \pageref{gls:common-marked-cycle-estimates}\\*
\hspace*{1em}Estimates for all hub pairs & $q_{u,u^{\prime}},\phi_{u,u^{\prime}},\kappa^{u,u^{\prime}}$ & \pageref{gls:common-marked-cycle-estimates:all-pairs}\\
\addlinespace[.35ex]
\textbf{Common ordinary cycle weights and absorber counts} & $\mathcal C_{u,u^{\prime}},\phi_{u,u^{\prime}}$ & \pageref{gls:common-ordinary-cycle-weights-and-absorber-counts}\\*
\hspace*{1em}One-class templates for untyped undirected $r$-cycles & $\mathfrak T_r$ & \pageref{gls:one-class-templates}\\
\addlinespace[.35ex]
\textbf{Common-path families for marked cycles} & $\mathcal F_j(v,v^{\prime};u,u^{\prime})$ & \pageref{gls:common-path-families-for-marked-cycles-two-hubs}\\*
\hspace*{1em}Rooted cycles of a tuple $\mathbf z$ & $C_j(v,\mathbf z),C_j(v^{\prime},\mathbf z)$ & \pageref{gls:common-path-families-for-marked-cycles-two-hubs:rooted}\\
\addlinespace[.35ex]
\textbf{Common spoke neighborhoods and selected subsets} &  & \pageref{gls:common-typed-neighborhoods-and-restricted-cycle-path-families}\\*
\hspace*{1em}Potential vertex loads for two hubs & $Z_{v,j}(\mathcal Q;\kappa,\phi)$ & \pageref{gls:common-typed-neighborhoods-and-restricted-cycle-path-families:loads}\\*
\hspace*{1em}Restricted common-cycle and common-path families & $\mathcal C^{A,B}(u,u^{\prime})$; $\mathcal F_j^{A,B}(v,v^{\prime};u,u^{\prime})$ & \pageref{gls:common-typed-neighborhoods-and-restricted-cycle-path-families:families}\\
\addlinespace[.35ex]
\textbf{Compatible hubs of marked cycles} & $\mathcal C^K_{c,b}(R),U_C$ & \pageref{gls:compatible-hubs-and-common-marked-cycles}\\*
\hspace*{1em}Common marked cycles & $\mathcal C(u,u^{\prime})$ & \pageref{gls:compatible-hubs-and-common-marked-cycles:common-cycles}\\*
\hspace*{1em}Hubs with the prescribed spokes, rim arcs not required & $\widehat U_C(\mathcal Q)$ & \pageref{gls:potential-compatible-hub-count}\\
\addlinespace[.35ex]
\textbf{Composition of endpoint matrices} & $K_{i-1}\star K_i$ & \pageref{gls:composition-of-endpoint-matrices}\\*
\hspace*{1em}Joint weightings and their marginals & $w$ & \pageref{gls:composition-of-endpoint-matrices:joint}\\
\addlinespace[.35ex]
\textbf{Cycle divisibility} & $C_r$-divisible & \pageref{gls:cycle-divisibility}\\
\addlinespace[.35ex]
\textbf{Cycle weight and absorber estimates} &  & \pageref{gls:cycle-weight-and-absorber-estimates}\\
\addlinespace[.35ex]
\textbf{Cyclic-partite graphs} & $\ell$-cyclic graphs &
\pageref{gls:cyclic-partite-graph-and-interface}\\
\addlinespace[.35ex]
\textbf{Dirac threshold for a set of allowed cycle lengths} & $\delta_{\mathcal S}=\sup_{r\in\mathcal S}\delta_{C_r}$ & \pageref{gls:threshold-for-a-set-of-cycle-lengths}\\
\addlinespace[.35ex]
\textbf{Dirac threshold for cycle decompositions} & $\delta_{C_r}$ & \pageref{gls:cycle-decomposition-threshold}\\
\addlinespace[.35ex]
\textbf{Dirac threshold for fractional cycle decompositions} & $\delta^*_{C_r}$ & \pageref{gls:fractional-cycle-decomposition-threshold}\\
\addlinespace[.35ex]
\textbf{Dirac threshold for resolvable cycle decompositions} & $\delta^{\rm res}_{C_r}$; regular graphs & \pageref{gls:resolvable-cycle-decomposition-threshold}\\
\addlinespace[.35ex]
\textbf{Explicit values of the Dirac thresholds for cycle decompositions} & $\tau_r$ & \pageref{gls:explicit-cycle-threshold-constants}\\
\addlinespace[.35ex]
\textbf{Extended graphs (ordinary/untyped)} & $\mathcal G=(V,U,R,H)$ & \pageref{gls:extended-graph-ordinary-untyped}\\
\addlinespace[.35ex]
\textbf{Extended subgraphs (ordinary)} & $\mathcal G^{\prime}\subseteq\mathcal G$ & \pageref{gls:extended-subgraph-and-induced-restriction-ordinary}\\*
\hspace*{1em}Induced restrictions & $\mathcal G[S]$ & \pageref{gls:extended-subgraph-and-induced-restriction-ordinary:induced}\\
\addlinespace[.35ex]
\textbf{Extending lists} & $\lambda$-extending in $D$ & \pageref{gls:extending-lists}\\
\addlinespace[.35ex]
\textbf{Fractional graph decompositions} & $\mathcal C_F(G)$; $\omega$ & \pageref{gls:fractional-decomposition-with-capacities}\\
\addlinespace[.35ex]
\textbf{Graph decompositions} & $F$-decomposition & \pageref{gls:cycle-decomposition-and-resolvability}\\*
\hspace*{1em}Resolvable decompositions &  & \pageref{gls:cycle-decomposition-and-resolvability:resolvable}\\*
\hspace*{1em}Packings and factors &  & \pageref{gls:cycle-decomposition-and-resolvability:packings-factors}\\
\addlinespace[.35ex]
\textbf{Hierarchy of constants} & $\ll$ & \pageref{gls:hierarchy-of-constants}\\
\addlinespace[.35ex]
\textbf{Indexed wheel hypergraph for preparation} & $\mathcal H(\sigma)$ & \pageref{gls:indexed-wheel-hypergraph-for-preparation}\\*
\hspace*{1em}Realized candidates & $\sigma|_{\iota(i)}=s_i$ & \pageref{gls:indexed-wheel-hypergraph-for-preparation:realized}\\*
\hspace*{1em}Deletion of rim-edge vertices & $\mathcal H_F$ & \pageref{gls:indexed-wheel-hypergraph-for-preparation:deleted}\\
\addlinespace[.35ex]
\textbf{Interval assignments and their spoke graphs} & $(\mathcal I_w),(S_w)$;\newline $Y_w,B_w,H^0,H^K$ & \pageref{gls:interval-assignments-and-their-spoke-graphs}\\
\addlinespace[.35ex]
\textbf{Junctions of a path} & $x_{cj}(P)$, $0\le j\le d$ & \pageref{gls:junctions-of-a-path}\\
\addlinespace[.35ex]
\textbf{Labeled absorbers} & $\mathcal A_{\mathcal C}^{\mathcal T}(X)$ & \pageref{gls:labeled-embeddings-of-absorber-templates}\\*
\hspace*{1em}Embedding and rooted embedding convention &  & \pageref{gls:labeled-embeddings-of-absorber-templates:embedding-convention}\\
\addlinespace[.35ex]
\textbf{Large-cut condition} & $(\delta,h)$ & \pageref{gls:large-cut-condition}\\
\addlinespace[.35ex]
\textbf{Local tuples and packing pairs} & $(A,B;X,Y)$; $(A,B)$ & \pageref{gls:local-tuples-and-packing-pairs}, \pageref{gls:local-tuples-and-packing-pairs:marked}\\
\addlinespace[.35ex]
\textbf{Locally balanced capacities} &  & \pageref{gls:local-balance-and-cyclic-degree}\\
\addlinespace[.35ex]
\textbf{Marked completion host} & $\mathcal Q,\mathfrak E^{\rm mark}$ & \pageref{gls:marked-completion-host}\\
\addlinespace[.35ex]
\textbf{Marked directed cycles} & $C$ & \pageref{gls:unmarked-and-marked-directed-cycles-marked-head}\\*
\hspace*{1em}Marked head and associated vertex types & $y_C,t_C$ & \pageref{gls:marked-head}\\
\addlinespace[.35ex]
\textbf{Marked endpoint assignment graphs} & $D_{x,i}$ & \pageref{gls:marked-endpoint-assignment-graphs}\\*
\hspace*{1em}Potential assignment graphs & $\overline D_{x,i}$ & \pageref{gls:marked-endpoint-assignment-graphs:potential}\\*
\hspace*{1em}Neighbors in $Q_{x,i}$ and $P_{x,i}$ & $\mathcal N_{x,i},\mathcal M_{x,i}$ & \pageref{gls:marked-endpoint-assignment-graphs:neighborhoods}\\*
\hspace*{1em}Opposite endpoints and nearby arcs & $\ell_{x,i},\mathcal E_{x,i}(a')$ & \pageref{gls:marked-endpoint-assignment-graphs}\\*
\hspace*{1em}Potential rim digraphs & $\overline R^0,\overline R^K$ & \pageref{gls:marked-endpoint-assignment-graphs:potential-rims}\\
\addlinespace[.35ex]
\textbf{Marked local cycle families and potential vertex loads} & $\mathcal C^K_{c,b}(P;A)$ & \pageref{gls:marked-local-cycle-families-and-potential-vertex-loads}\\*
\hspace*{1em}Potential vertex loads at one hub & $\widehat Z^A_{v,u,j}$ & \pageref{gls:marked-local-cycle-families-and-potential-vertex-loads:vertex-loads}\\*
\hspace*{1em}Cycles at one hub in the typed graph & $\mathcal C^A(u)$ & \pageref{gls:marked-local-cycle-families-and-potential-vertex-loads:actual-cycles}\\
\addlinespace[.35ex]
\textbf{Marked random completion subgraph} & $\mathcal B=(R^0,R^K,H^0,H^K)$ & \pageref{gls:marked-completion-sample}\\*
\hspace*{1em}States of a physical edge & $\mathsf{state}_j(x\to y)$; $\bot$ & \pageref{gls:marked-completion-sample:states}\\
\addlinespace[.35ex]
\textbf{Marked weighting estimates} & $(\mathrm{MH}1)$--$(\mathrm{MH}3)$ & \pageref{gls:marked-host-estimates}\\
\addlinespace[.35ex]
\textbf{Marked wheel absorbers} & marked $c$-wheel absorber for $L$ & \pageref{gls:marked-wheel-absorbers}\\*
\hspace*{1em}Marked wheel transformers & marked $c$-wheel transformer for $L_1,L_2$ & \pageref{gls:marked-wheel-absorbers}\\
\addlinespace[.35ex]
\textbf{Marked wheel divisibility} & marked $c$-wheel-divisibility & \pageref{gls:marked-wheel-divisibility}\\
\addlinespace[.35ex]
\textbf{Marked wheel packings and decompositions} &  & \pageref{gls:typed-wheel-packings-and-decompositions}\\*
\hspace*{1em}Fractional marked wheel decompositions &  & \pageref{gls:typed-wheel-packings-and-decompositions:fractional}\\
\addlinespace[.35ex]
\textbf{Marked wheels} & $\mathcal W_c^K(\mathcal Q)$ & \pageref{gls:marked-wheels}\\
\addlinespace[.35ex]
\textbf{Minimum cycle length of a permutation} & $L_\pi$ & \pageref{gls:shortest-permutation-cycle-and-separation-graph}\\*
\hspace*{1em}Graph of pairs at $\pi$-distance at most $b$ & $F_{\pi,\le b}$ & \pageref{gls:shortest-permutation-cycle-and-separation-graph:separation-graph}\\
\addlinespace[.35ex]
\textbf{Multihypergraphs and incidence maps} & $\mathcal H,\iota_{\mathcal H}$ & \pageref{gls:indexed-hypergraphs-and-incidence-map}\\
\addlinespace[.35ex]
\textbf{One- and two-edge extension sets} & $N_j,N_{00},N_{0K}$ & \pageref{gls:one-and-two-edge-extension-sets}\\
\addlinespace[.35ex]
\textbf{One-hub marked cycle and common-path families} & $\mathcal C(u)$; $\mathcal F_j(v,v^{\prime};u)$ & \pageref{gls:one-hub-marked-cycle-and-common-path-families}\\*
\hspace*{1em}Restriction of the free vertices to $A$ & $\mathcal F_j^A(v,v^{\prime};u)$ & \pageref{gls:one-hub-marked-cycle-and-common-path-families:restricted}\\
\addlinespace[.35ex]
\textbf{Ordinary and long classes of factors} & classes of prescribed factors & \pageref{gls:ordinary-and-long-classes-of-factors}\\
\addlinespace[.35ex]
\textbf{Ordinary completion host} & $\mathcal Q$ & \pageref{gls:ordinary-completion-host}\\
\addlinespace[.35ex]
\textbf{Ordinary local cycle families and potential vertex loads} & $\mathcal C_r(P;F),\mathcal C_J$;\newline $\phi_J,\ell_v$ & \pageref{gls:ordinary-local-cycle-families-and-potential-vertex-loads}\\*
\hspace*{1em}Potential vertex loads for a hub set $J$ & $Z_{v,J}$ & \pageref{gls:ordinary-local-cycle-families-and-potential-vertex-loads:vertex-loads}\\
\addlinespace[.35ex]
\textbf{Ordinary random completion subgraph} & $\mathcal B=(R,H)$ & \pageref{gls:ordinary-completion-sample}\\
\addlinespace[.35ex]
\textbf{Ordinary rim and spoke load operators} & $\mathcal L_R,\mathcal L_H$ & \pageref{gls:ordinary-rim-and-spoke-load-operators}\\
\addlinespace[.35ex]
\textbf{Ordinary wheel absorbers} & $r$-wheel absorber for $L$ & \pageref{gls:ordinary-wheel-absorbers}, \pageref{gls:ordinary-wheel-absorbers:formal}\\
\addlinespace[.35ex]
\textbf{Ordinary wheel divisibility} & $r$-wheel-divisible & \pageref{gls:ordinary-wheel-divisibility}\\
\addlinespace[.35ex]
\textbf{Ordinary wheel packings and decompositions} &  & \pageref{gls:ordinary-wheel-packings-and-decompositions}\\*
\hspace*{1em}Fractional wheel decompositions & $\mathcal W_r(\mathcal G)$ & \pageref{gls:ordinary-wheel-packings-and-decompositions:fractional}\\
\addlinespace[.35ex]
\textbf{Ordinary wheel transformers} & $r$-wheel transformer & \pageref{gls:ordinary-wheel-transformers}, \pageref{gls:ordinary-wheel-transformers:formal}\\
\addlinespace[.35ex]
\textbf{Paired absorbers for two vertex classes} & $\mathcal A_{\mathcal C}(X)$ & \pageref{gls:paired-cycle-factor-absorbers:two-class}\\
\addlinespace[.35ex]
\textbf{Part-preserving edge-bijective homomorphism} & $\psi:L\to L^{\prime}$ & \pageref{gls:part-preserving-edge-bijective-homomorphism}\\
\addlinespace[.35ex]
\textbf{Part-respecting cycles} & part-respecting $C_\ell$ & \pageref{gls:part-respecting-cycles}\\
\addlinespace[.35ex]
\textbf{Path weightings and endpoint matrices} &  &
\pageref{gls:path-weighting-edge-load-and-endpoint-matrix}\\*
\hspace*{1em}Path weightings & $\lambda$ & \pageref{gls:path-weighting-edge-load-and-endpoint-matrix:weighting}\\*
\hspace*{1em}Loads on pairs of consecutive vertices &  & \pageref{gls:path-weighting-edge-load-and-endpoint-matrix:edge-load}\\*
\hspace*{1em}Endpoint matrices &  & \pageref{gls:path-weighting-edge-load-and-endpoint-matrix:endpoint-matrix}\\*
\hspace*{1em}Capacities balanced at a class &  & \pageref{gls:path-weighting-edge-load-and-endpoint-matrix:weighted-balance}\\
\addlinespace[.35ex]
\textbf{Permutation distance and separation} & $\operatorname{dist}_\pi$; $(b,\pi)$-separated & \pageref{gls:permutation-distance-and-separation}\\
\addlinespace[.35ex]
\textbf{Physical arcs} & ordered physical edges & \pageref{gls:directed-physical-arcs-allowed-by-separation}\\
\addlinespace[.35ex]
\textbf{Physical edge sets} & $E_{\rm phys}(F),E_{\rm phys}(\mathcal Q)$ & \pageref{gls:physical-edge-sets}\\
\addlinespace[.35ex]
\textbf{Physical image map} & $\operatorname{phys}$ & \pageref{gls:physical-image}\\
\addlinespace[.35ex]
\textbf{Physical injectivity} &  & \pageref{gls:physical-injectivity}\\
\addlinespace[.35ex]
\textbf{Potential marked wheel loads} & $\mathfrak E_P,\mathcal W_0,\widehat L_e$ & \pageref{gls:potential-marked-wheel-loads}\\
\addlinespace[.35ex]
\textbf{Potential ordinary wheel loads and configuration counts} & $\mathcal W_r(P;F),\widehat L_e$ & \pageref{gls:potential-ordinary-wheel-loads-and-configuration-counts}\\*
\hspace*{1em}Normalized count of pairs $(u,S)$ for a prescribed rim edge $e$ & $\widehat I_e$ & \pageref{gls:potential-ordinary-wheel-loads-and-configuration-counts:rim-count}\\*
\hspace*{1em}Potential transfer counts & $\widehat T_{v,u,u^{\prime}}$ & \pageref{gls:potential-ordinary-wheel-loads-and-configuration-counts:transfer-count}\\
\addlinespace[.35ex]
\textbf{Preparation: potential loads and weighted wheel sums} & $Z^F_{e,a},Z_{e,a}$ & \pageref{gls:preparation-potential-loads-and-hub-totals}\\*
\hspace*{1em}Total weights of realized unmarked $r$-wheel candidates at $w$ & $T^F_{r,w}$ (rim edges avoiding $E(F)$), $T_{r,w}$ & \pageref{gls:preparation-potential-loads-and-hub-totals:hub-totals}\\
\addlinespace[.35ex]
\textbf{Raw interval sample} & $(\mathcal X_w^g),(B_{w,x})$ & \pageref{gls:raw-interval-sample}\\*
\hspace*{1em}Activation, start-color and label-color variables & $A_{w,a}$, $G_{w,a}$, $B_{w,x}$ & \pageref{gls:raw-interval-sample:variables}\\*
\hspace*{1em}Interval colors and label colors & elements of $\Gamma$ and $\Sigma$ & \pageref{gls:raw-interval-sample:variables}\\
\addlinespace[.35ex]
\textbf{Restricted balance differences} & $b_{\mathcal Q}^{A,B}$ (ordinary) & \pageref{gls:restricted-balance-differences}\\*
\hspace*{1em}Marked restricted differences & $a^{+,A,B},a^{-,A,B}$;\newline $a^{K,A,B},a^{{\rm hub},A}$ & \pageref{gls:restricted-balance-differences:marked}\\*
\hspace*{1em}Marked balance differences & $a^+,a^-,a^K$; $a^{\rm hub}$ & \pageref{gls:unrestricted-marked-completion-differences}\\*
\hspace*{1em}Restricted balance norm & $\|\mathbf a^{A,B}\|_{X,Y}$ & \pageref{gls:restricted-balance-differences:norm}\\
\addlinespace[.35ex]
\textbf{Rim-load correction configurations} & $\mathcal S(e,u)$ & \pageref{gls:rim-load-correction-configurations}\\*
\hspace*{1em}Vertex sets defined from $P$ and $F$ & $\mathcal S_P(e)$ & \pageref{gls:rim-load-correction-configurations:parent}\\
\addlinespace[.35ex]
\textbf{Separated marked wheel family} & $\mathcal W(\mathcal Q)$ & \pageref{gls:separated-wheel-families}\\
\addlinespace[.35ex]
\textbf{Spoke assignment from intervals} & $\sigma_{\mathcal X}$ & \pageref{gls:spoke-color-assignment-from-intervals}\\
\addlinespace[.35ex]
\textbf{Spoke-load transfer configurations} & $\mathcal T(v,u,u^{\prime})$ & \pageref{gls:spoke-load-transfer-configurations}\\*
\hspace*{1em}Configurations in $(P-E(F),V\times U)$ & $\mathcal T_P(v;u,u^{\prime})$ & \pageref{gls:spoke-load-transfer-configurations:parent}\\
\addlinespace[.35ex]
\textbf{Star of a set of vertices and hubs} & $\operatorname{star}(D;X)$ & \pageref{gls:star-of-a-vertex-hub-pair}\\
\addlinespace[.35ex]
\textbf{Successor intervals} & $I$ & \pageref{gls:successor-intervals-and-extended-disjointness}\\*
\hspace*{1em}Terminal successor and extended interval & $I^+$; $I\cup\{I^+\}$ & \pageref{gls:successor-intervals-and-extended-disjointness:extended}\\*
\hspace*{1em}Pairwise disjoint extended intervals &  & \pageref{gls:successor-intervals-and-extended-disjointness:disjointness}\\
\addlinespace[.35ex]
\textbf{Triangle endpoint families and loads} & $\mathcal T_x$ & \pageref{gls:triangle-endpoint-families-and-loads}\\*
\hspace*{1em}Potential endpoint loads & $Z_{x,v},Z_{x,u}$ & \pageref{gls:triangle-endpoint-families-and-loads:endpoint-loads}\\
\addlinespace[.35ex]
\textbf{Typed arcs and spokes} & $(x\to y,j)$, $(xu,j)$; $\operatorname{type}(e)$ & \pageref{gls:typed-arcs-and-spokes}\\*
\hspace*{1em}Unmarked and marked arcs and spokes & types $0$ and $K$ & \pageref{gls:untyped-unmarked-and-marked:types}\\
\addlinespace[.35ex]
\textbf{Typed extended graph} & $\mathcal Q=(R^0,R^K,H^0,H^K)$ & \pageref{gls:typed-extended-graph}\\
\addlinespace[.35ex]
\textbf{Typed extended subgraph and restriction} & $\mathcal Q^{\prime}\subseteq\mathcal Q$; $\mathcal Q[A\cup B]$ & \pageref{gls:typed-extended-subgraph-and-restriction}\\
\addlinespace[.35ex]
\textbf{Unmarked wheels} & unmarked $r$-wheel & \pageref{gls:unmarked-wheels}\\
\addlinespace[.35ex]
\textbf{Unreserved part of a prescribed factor} & $F_u^\circ$, ordinary class & \pageref{gls:complement-of-a-prescribed-factor}\\*
\hspace*{1em}Long class & $F_u^\circ$ & \pageref{gls:complement-of-a-prescribed-factor:long}\\
\addlinespace[.35ex]
\textbf{Untyped and ordinary graphs and wheels} &  & \pageref{gls:untyped-unmarked-and-marked}\\
\addlinespace[.35ex]
\textbf{Vortex} & $(\beta,\epsilon,\varrho_*,m_*)$-vortex & \pageref{gls:vortex}\\*
\hspace*{1em}Levels of a vortex & level $i$: $(V_i,U_i)$ & \pageref{gls:vortex:levels}\\
\addlinespace[.35ex]
\textbf{Weighted degrees and codegrees} & $d_w(v),d_w(u,v)$ & \pageref{gls:weighted-hypergraph-degrees-and-fractional-matchings}\\*
\hspace*{1em}Fractional and perfect fractional matchings &  & \pageref{gls:weighted-hypergraph-degrees-and-fractional-matchings:fractional-matchings}\\
\addlinespace[.35ex]
\textbf{Wheels, rims, hubs and spokes} & $W(C,u)$ & \pageref{gls:wheel-rim-hub-and-spokes}\\
\addlinespace[.35ex]
\end{longtable}
\endgroup

{\footnotesize \obeylines \parindent=0pt
\vspace{0.3cm}
Dong Yeap Kang, Department of Mathematical Sciences, KAIST, Daejeon, South Korea
{\footnotesize \parindent=0pt
\begin{flushleft}
{\it{E-mail address}: \tt{bfsdfs@gmail.com}} 
\end{flushleft}

\vspace{0.3cm}
Abhishek Methuku, Department of Mathematics, University of Illinois Urbana--Champaign, Urbana, IL, United States

{\footnotesize \parindent=0pt
\begin{flushleft}
{\it{E-mail address}: \tt{abhishekmethuku@gmail.com}}
\end{flushleft}
}

\vspace{0.3cm}
Pablo Oviedo, School of Mathematics, University of Birmingham, Edgbaston, Birmingham B15 2TT, United Kingdom
}

{\footnotesize \parindent=0pt
\begin{flushleft}
{\it{E-mail address}: \tt{pablo.ovitim@gmail.com}}
\end{flushleft}
}

}
\end{document}